\documentclass[11pt,a4paper,twoside,openright]{book}

\newif\ifthesisedoc
\thesisedocfalse

\newcommand{\ThesisDepositYear}{2026}
\newcommand{\ThesisAuthor}{Enea Monzio Compagnoni}
\newcommand{\ThesisTitle}{Modern optimizers as noise-shaping mechanisms. A stochastic differential equation perspective}

\newcommand{\ThesisFacultyApprovalDate}{15.~September~2026}

\newcommand{\ThesisFirstSupervisor}{Prof.~Dr.~Aurelien Lucchi}
\newcommand{\ThesisSecondSupervisor}{Prof.~Dr.~Heiko Schuldt}
\newcommand{\ThesisExternalExpert}{Dr.~Sebastian Urban Stich}
\newcommand{\ThesisDean}{Prof.~Dr.~Heiko Schuldt}

\usepackage[
  a4paper,
  inner=28mm,
  outer=40mm,
  top=28mm,
  bottom=32mm,
  includehead,
  headheight=15pt
]{geometry}

\usepackage{emptypage}

\usepackage[utf8]{inputenc}
\usepackage[T1]{fontenc}
\usepackage[english]{babel}

\usepackage{amsmath,amssymb,amsfonts,amsthm}
\usepackage{newpxtext,newpxmath}
\renewcommand{\Tilde}[1]{\widetilde{#1}}
\usepackage[tracking=true]{microtype}
\usepackage{bm}
\usepackage{mathtools}
\usepackage{nicefrac}
\usepackage{graphicx}
\usepackage{float}
\usepackage{subcaption}
\usepackage{booktabs}
\usepackage{multirow}
\usepackage{threeparttable}
\usepackage{makecell}
\usepackage{rotating}
\usepackage{textpos}
\usepackage{pifont}
\usepackage{wrapfig}
\usepackage{tabularx}
\usepackage{array}
\usepackage{longtable}

\usepackage{algorithm}
\usepackage{algpseudocode}
\makeatletter
\providecommand{\theHALG@line}{}
\renewcommand{\theHALG@line}{\arabic{algorithm}.\arabic{ALG@line}}
\makeatother

\usepackage[dvipsnames]{xcolor}
\definecolor{thesisblue}{HTML}{0072BC}
\definecolor{thesisgray}{gray}{0.35}
\definecolor{thesislight}{gray}{0.96}
\usepackage{tikz}
\usetikzlibrary{arrows.meta,positioning,shapes.multipart,calc}
\usepackage[most]{tcolorbox}
\tcbuselibrary{breakable}
\usepackage{titlesec}
\usepackage{comment}
\usepackage{enumerate}
\usepackage{enumitem}
\usepackage{refcount}
\usepackage{authblk}
\usepackage{url}
\usepackage{xurl}

\setlist{itemsep=0.18em,topsep=0.35em,parsep=0.1em}

\newtcolorbox{takeawaybox}[1][]{
  breakable,
  enhanced,
  colback=thesislight,
  colframe=black!28,
  boxrule=0.35pt,
  arc=1mm,
  left=7pt,
  right=7pt,
  top=7pt,
  bottom=7pt,
  fonttitle=\bfseries\scshape,
  coltitle=black,
  title={Chapter takeaway},
  #1
}

\newtcolorbox{guidingbox}[1][]{
  breakable,
  enhanced,
  colback=thesisblue!4,
  colframe=thesisblue!55!black,
  boxrule=0.45pt,
  arc=1mm,
  left=7pt,
  right=7pt,
  top=7pt,
  bottom=7pt,
  fonttitle=\bfseries\scshape,
  coltitle=black,
  title={Guiding question},
  #1
}

\newtcolorbox{readerbox}[1][]{
  breakable,
  enhanced,
  colback=black!2,
  colframe=black!35,
  boxrule=0.35pt,
  arc=1mm,
  left=7pt,
  right=7pt,
  top=7pt,
  bottom=7pt,
  fonttitle=\bfseries\scshape,
  coltitle=black,
  title={Reader guide},
  #1
}

\newcommand{\paperbasedon}[2]{%
  \par\medskip\noindent
  {\small\textit{This chapter is based on #1.}}\par\medskip
}

\newenvironment{partintro}[1]{%
  \cleardoublepage
  \thispagestyle{plain}
  \vspace*{0.15\textheight}
  {\Large\scshape\color{thesisblue}#1\par}
  \vspace{0.8em}
  {\color{black!35}\rule{\textwidth}{0.4pt}\par}
  \vspace{1.1em}
  \begin{quote}\large
}{%
  \end{quote}
  \cleardoublepage
}

\titleformat{\chapter}[display]
  {\normalfont\huge\scshape\color{black}}
  {\filleft\fontsize{58}{60}\selectfont\color{black!22}\thechapter}
  {-0.6em}
  {\color{thesisblue}\titlerule[0.5pt]\vspace{1.0ex}\filright}
  [\vspace{1.0ex}{\color{black!30}\titlerule[0.4pt]}]
\titleformat{name=\chapter,numberless}[display]
  {\normalfont\huge\scshape\color{black}}
  {}
  {0pt}
  {\color{thesisblue}\titlerule[0.5pt]\vspace{1.0ex}\filright}
  [\vspace{1.0ex}{\color{black!30}\titlerule[0.4pt]}]
\titlespacing*{\chapter}{0pt}{1.8em}{2.6em}

\titleformat{\section}
  {\normalfont\Large\bfseries\color{thesisblue}}
  {\thesection}{0.75em}{}
\titleformat{\subsection}
  {\normalfont\large\bfseries}
  {\thesubsection}{0.7em}{}
\titleformat{\paragraph}[runin]
  {\normalfont\bfseries}
  {}{0pt}{}

\usepackage{fancyhdr}
\fancypagestyle{plain}{
  \fancyhf{}
  \fancyhead[LE,RO]{\small\thepage}

}

\usepackage[
  colorlinks=true,
  linktoc=page,
  linkcolor=thesisblue,
  citecolor=teal,
  urlcolor=thesisblue,
  pdfauthor={Enea Monzio Compagnoni},
  pdftitle={\ThesisTitle},
  pdfkeywords={stochastic optimization, stochastic differential equations, noise shaping, adaptive methods, compression, differential privacy}
]{hyperref}
\usepackage[capitalize,noabbrev]{cleveref}

\usepackage[round,authoryear]{natbib}
\theoremstyle{plain}
\newtheorem{theorem}{Theorem}[chapter]
\newtheorem{proposition}[theorem]{Proposition}
\newtheorem{lemma}[theorem]{Lemma}
\newtheorem{corollary}[theorem]{Corollary}

\theoremstyle{definition}
\newtheorem{definition}[theorem]{Definition}
\newtheorem{assumption}[theorem]{Assumption}

\theoremstyle{remark}
\newtheorem{remark}[theorem]{Remark}
\newtheorem{example}[theorem]{Example}

\def\floor#1{\lfloor #1 \rfloor}
\def\1{\bm{1}}

\def\rf{{\textnormal{f}}}

\DeclareMathAlphabet{\mathsfit}{\encodingdefault}{\sfdefault}{m}{sl}
\SetMathAlphabet{\mathsfit}{bold}{\encodingdefault}{\sfdefault}{bx}{n}

\newcommand{\E}{\mathbb{E}}

\newcommand{\R}{\mathbb{R}}

\newcommand{\Var}{\mathrm{Var}}

\newcommand{\Cov}{\mathrm{Cov}}

\DeclareMathOperator{\sign}{sign}
\DeclareMathOperator{\Tr}{Tr}

\newcommand{\bigO}{\mathcal{O}}
\newcommand{\bigo}{\mathcal{O}}

\newcommand*\diff{\mathop{}\!\mathrm{d}}

\newcommand{\tr}{\text{Tr}}

\newcommand{\shgd}{\scalebox{0.6}{\text{SHGD}}}
\newcommand{\seg}{\scalebox{0.6}{\text{SEG}}}
\newcommand{\bgamma}{{\boldsymbol{\gamma}}}

\newcommand{\Prob}{\mathbb{P}}

\providecommand{\norm}[1]{\left\| #1 \right\|}
\providecommand{\abs}[1]{\left| #1 \right|}

\providecommand{\erf}{\text{Erf}}

\DeclareMathOperator{\diag}{diag}

\def \lf{\left\lfloor}
\def \rf{\right\rfloor}

\newcommand{\eqdef}{\coloneqq}

\renewcommand{\a}{{\bf a}}

\newcommand{\x}{{\bf x}}

\newtcolorbox{mybox}[2][]{
  colframe = white,
  colback  = gray!7,
  #1
}

\newcommand\Tstrut{\rule{0pt}{4.6ex}}
\newcommand\Bstrut{\rule[-2.4ex]{0pt}{0pt}}
\newcommand{\TBstrut}{\Tstrut\Bstrut}

\newcommand{\cmark}{\textcolor{green!50!black}{\ding{51}}}
\newcommand{\xmark}{\textcolor{red!70!black}{\ding{55}}}

\definecolor{emphcoral}{HTML}{FF6F61}
\definecolor{emphverm}{HTML}{E34234}
\definecolor{emphrasp}{HTML}{D63A5C}
\definecolor{burgundy}{HTML}{B38A5F}
\definecolor{emphgreen}{HTML}{00AA00}
\definecolor{emphcyan}{HTML}{00CCCC}
\definecolor{emphorange}{HTML}{FF6600}
\definecolor{emphblue}{HTML}{1F4E79}
\definecolor{emphviolet}{HTML}{6F42C1}
\definecolor{darkgreen}{rgb}{0.0,0.5,0.0}

\usepackage{silence}
\title{\ThesisTitle}
\author{Enea Monzio Compagnoni}
\date{\ThesisDepositYear}

\begin{document}

\frontmatter

\begin{titlepage}
  \thispagestyle{empty}
  \centering
  \hypersetup{urlcolor=black,linkcolor=black}
  \vspace*{5mm}

  {\fontsize{25}{31}\selectfont\bfseries
    Modern Optimizers as Noise-Shaping Mechanisms\par}
  \vspace{5mm}
  {\fontsize{19}{24}\selectfont
    A Stochastic Differential Equation Perspective\par}

  \vspace{18mm}
  {\large
    \textbf{Inauguraldissertation}\par
    zur\par
    Erlangung der W\"urde eines Doktors der Philosophie\par
    vorgelegt der\par
    Philosophisch-Naturwissenschaftlichen Fakult\"at\par
    der Universit\"at Basel\par
  }

  \vspace{12mm}
  {\large von\par}
  \vspace{5mm}
  {\Large\bfseries \ThesisAuthor\par}

  \vfill
  {\large \ThesisDepositYear\par}
  \vspace{7mm}

  \ifthesisedoc
    {\small
      Originaldokument gespeichert auf dem Dokumentenserver
      der Universit\"at Basel\par
      \href{https://edoc.unibas.ch}{edoc.unibas.ch}\par
    }
    \vspace{5mm}
  \fi

\end{titlepage}

\thispagestyle{empty}
\begingroup
  \setlength{\parindent}{0pt}
  \setlength{\parskip}{0pt}
  \vspace*{12mm}

  Genehmigt von der Philosophisch-Naturwissenschaftlichen Fakult\"at\par
  \vspace{8mm}
  auf Antrag von\par
  \vspace{12mm}

  \begin{tabularx}{\textwidth}{@{}l@{\hspace{6mm}}X@{}}
    Erstbetreuer: & \ThesisFirstSupervisor \\[5mm]
    Zweitbetreuer: & \ThesisSecondSupervisor \\[5mm]
    Externer Experte: & \ThesisExternalExpert
  \end{tabularx}

  \vspace{24mm}
  Basel, den \ThesisFacultyApprovalDate\par

  \vspace{30mm}
  \vfill
  \begin{flushright}
    \ThesisDean\\[2mm]
    Dekan
  \end{flushright}
  \vspace*{18mm}
  \clearpage
\endgroup

\chapter*{Abstract}
\markboth{Abstract}{Abstract}
\addcontentsline{toc}{chapter}{Abstract}

Optimization is the engine that turns data and model architectures into trained predictors. Fine-grained optimization choices often determine not only whether training converges, but also which solutions are reached, how they generalize, how training scales to large systems, how information is communicated across compute nodes, and how privacy constraints are enforced. Modern stochastic optimization is governed not only by descent directions but also by how algorithms interact with the noise that enters the training process: Mini-batching, sharpness-aware perturbations, adaptive normalization, gradient compression, and differential privacy all reshape the stochastic forces acting on the parameters. The questions addressed in this thesis are therefore not merely theoretical: they are directly tied to practical training decisions. They ask whether an optimizer is biased toward flat or sharp regions, how AdamW hyperparameters should be scaled, whether adaptive methods are preferable for differentially private training, and whether communication-saving gradient-compression schemes remain stable. To this end, the thesis develops stochastic differential equations (SDEs) as a unifying language for exposing how algorithmic transformations affect optimization dynamics. Starting from a discrete optimizer, the methodology is to derive a continuous-time model and analyze its drift and diffusion: The drift captures the optimizer's average deterministic motion, while the diffusion captures the structure of the stochastic fluctuations around it. This decomposition allows us to extract the induced regularization, noise geometry, stability conditions, and hyperparameter scalings, and then test the resulting insights on the original algorithm.

The first part of the thesis studies how geometry enters stochastic optimization. For Sharpness-Aware Minimization and related variants, the derived SDEs show that the perturbation step modifies both the average motion and the stochastic fluctuations: the drift contains an implicit gradient-norm regularizer, while the mini-batch diffusion acquires Hessian-dependent terms. This explains why sharp regions become dynamically unfavorable, but also why the same mechanism can produce saddle-related failure modes. The thesis then moves from minimization to minimax optimization, where the dynamics are governed by vector fields rather than scalar potentials. SDEs for SGDA, SEG, and SHGD separate implicit vector-field regularization from explicit curvature correction, enabling comparison of their convergence behavior and quantification of the speed--performance trade-offs induced by extra-gradient and Hamiltonian-gradient updates.

The second part turns to how adaptivity of the optimizer interacts with gradient noise, whether the noise is endogenous, as in batch noise, or exogenous, as in privacy noise. For SignSGD, RMSprop(W), and Adam(W), the SDEs show that adaptive and sign-based methods do not merely tolerate noise better or worse than SGD; they change how noise enters the effective dynamics. In particular, noise can affect the drift itself, slowing the motion down while producing stationary losses and covariance structures that scale more favorably in high-noise or heavy-tailed regimes. This perspective yields scaling laws for AdamW-type methods and clarifies the stabilizing role of decoupled weight decay. The same mechanism is then studied under differential privacy, where the dominant noise is imposed by the privacy budget. For DP-SGD and DP-SignSGD, the SDEs reveal different privacy-utility trade-offs and different tuning behavior: in the regimes studied, adaptive methods are best under strong privacy constraints and have optimal learning rates that are far less sensitive to the privacy budget.

The third part studies how gradient compression alters stochastic dynamics and tests the limits of the SDE methodology itself. In distributed learning, the SDEs separate mini-batch noise, client averaging, and compression noise. This distinction explains why unbiased compression can be fragile under large or heavy-tailed gradients, while sign compression inherits a normalization effect that improves robustness. The resulting models also yield scaling rules linking the learning rate, batch size, compression rate, and number of clients. Finally, under $(L_0,L_1)$-smoothness, the thesis shows that classical SDEs may fail to capture the discrete stability thresholds that determine whether training remains stable. To address this, it introduces stability-corrected SDEs that capture relevant learning-rate restrictions in known cases and prescribe novel, insightful ones in previously unstudied cases.

Overall, the thesis shows that modern optimizers should be understood as noise-shaping mechanisms, rather than as noisy versions of deterministic descent. Its contribution is to make this claim operational: for each algorithmic mechanism, the SDE identifies how this affects the dynamics. This yields concrete predictions about flatness and saddle behavior, speed--performance trade-offs, high-noise and privacy training regimes, compression robustness, and even identifies and addresses a limitation of the classical SDE methodology. These insights are tested on the original discrete algorithms, so the SDE is used as a diagnostic bridge between optimizer design and training behavior, not as an endpoint in itself.
\chapter*{Acknowledgments}
\markboth{Acknowledgments}{Acknowledgments}
\addcontentsline{toc}{chapter}{Acknowledgments}

I would like to thank my advisor Aurelien Lucchi for his support, guidance, and trust throughout my doctorate. I am also grateful to my collaborators Antonio Orvieto, Hans Kersting, Frank Norbert Proske, Luca Biggio, Tianlin Liu, Rustem Islamov, Alessandro Stanghellini, Anastasiia Koloskova, Eduard Gorbunov, and all the co-authors of the papers on which this thesis is based. Their ideas, criticism, and generosity shaped much of the work collected here.

I thank the friends and colleagues who made the research environment in Basel and Z\"urich a pleasant and stimulating place to work. I am especially grateful to my wife Lien Van Herpe for her patience, encouragement, and constant support, and to my family for being present throughout the long process behind this thesis.

I gratefully acknowledge the financial support of the Swiss National Science Foundation, grant no.~207392, which funded the research in this thesis.

\cleardoublepage
\tableofcontents

\mainmatter


\chapter{Introduction and Thesis Overview}
\label{chap:introduction}

\begin{flushright}
\begin{minipage}{0.76\textwidth}
\itshape The stochasticity of an optimizer is not only a disturbance. It is part of the algorithm, and different algorithms shape it in different ways.
\end{minipage}
\end{flushright}
\vspace{0.6em}

\vspace{-0.5cm}

\section{Noise as structure}
\label{sec:intro_noise_as_structure}

The starting point of training is an optimization problem. Given model parameters $x\in\mathbb{R}^d$ and a loss function $f$, the goal is to find parameters with small loss,
\begin{equation*}
    \min_{x\in\mathbb{R}^d} f(x).
\end{equation*}
In its simplest form, gradient descent follows the full gradient,
\begin{equation*}
    x_{k+1}=x_k-\eta\nabla f(x_k).
\end{equation*}
In large-scale learning, however, computing the full gradient is often too expensive, and stochastic gradient descent replaces it by a mini-batch estimate $g(x_k)$ \citep{robbins1951stochastic},
\begin{equation*}
    x_{k+1}=x_k-\eta g(x_k).
\end{equation*}
This replacement is computationally essential, but it also changes the nature of the dynamics: the optimizer no longer follows only a deterministic descent direction. The update direction now contains a random component, and this randomness is not merely an error term to be averaged away. It becomes an active ingredient of the optimization dynamics. The natural question is then what the algorithm does with this randomness.

\begin{figure}[t]
    \centering
    \includegraphics[width=0.90\textwidth]{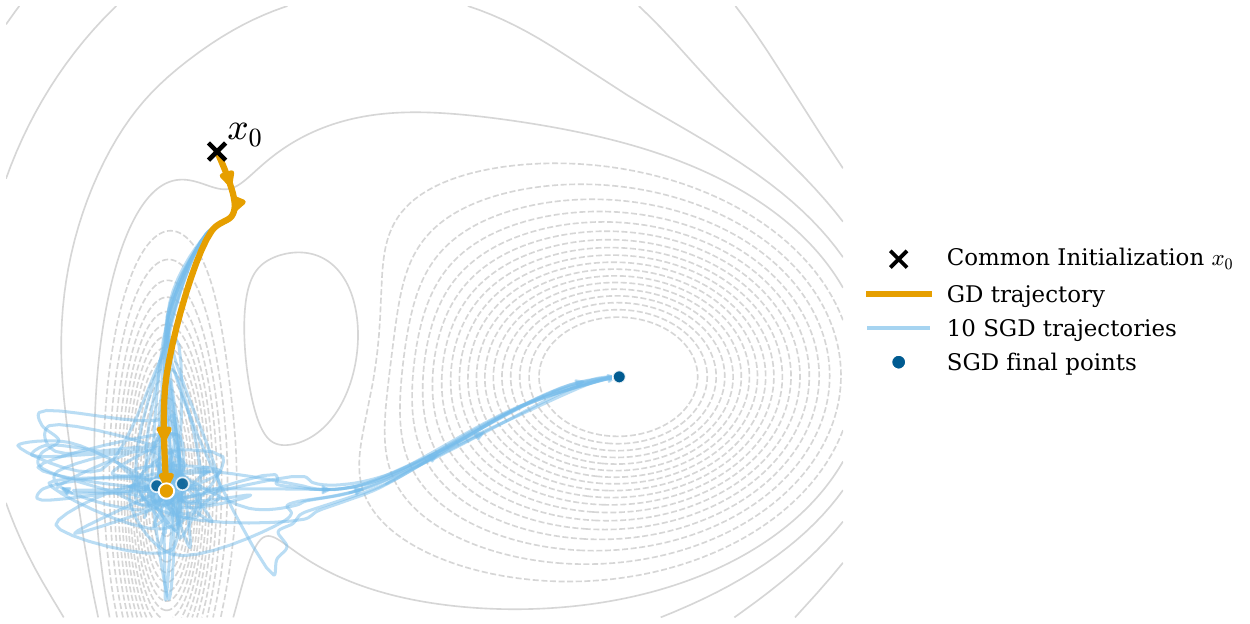}
    \caption{
    Effect of mini-batch noise on the regions explored by an optimizer. Starting from the same initialization $x_0$, full-batch gradient descent follows a single deterministic trajectory, while stochastic gradient descent generates multiple trajectories from different sampled gradients.     In this example, some stochastic trajectories remain near the sharp minimum, whereas others escape toward a flatter region.
    }
    \label{fig:intro_noise_changes_exploration}
\end{figure}

This question reappeared in different forms throughout the work that led to this thesis. A stochastic gradient would be sampled, but the algorithm would not simply follow it. Modern learning algorithms are not only procedures for descending a loss landscape. They are procedures for descending a loss landscape while injecting, reshaping, and exploiting noise. Sharpness-aware methods deliberately perturb the parameters before measuring the gradient \citep{foret2020sharpness}. Adaptive methods normalize coordinates or updates according to gradient magnitudes and their history \citep{duchi2011adagrad,hinton2012rmsprop,kingma2014adam,loshchilov2018decoupled}. Distributed methods compress gradients to reduce communication \citep{seide20141,alistarh2017qsgd,vogels2019powersgd}. Differentially private methods add exogenous Gaussian noise by design \citep{Dwork2014,Abadi2016}. Figure~\ref{fig:intro_noise_changes_exploration} illustrates this basic effect on a controlled finite-sum landscape.

The central claim of this thesis is that stochastic differential equations (SDEs) provide a powerful framework to model the dynamics of a stochastic optimizer: A well-chosen SDE separates two objects that are entangled in the algorithm: the effective deterministic force, encoded in the drift, and the effective stochastic force, encoded in the diffusion. Once these two objects are visible, one can ask precise questions. What implicit regularizer does the algorithm induce? Which directions of the landscape amplify the noise? How does adaptivity change the way noise impacts the dynamics? How should hyperparameters be rescaled?

The answer developed across the thesis is that SDEs make the noise-shaping role of modern optimizers legible. They turn qualitative algorithmic intuitions into quantities that can be computed, compared, and tested on the discrete algorithms.

\section{Why stochastic differential equations?}
\label{sec:intro_why_sdes}

\begin{figure}
    \centering
    \hspace{-1cm}
    \subfloat{{\includegraphics[width=0.49\linewidth]{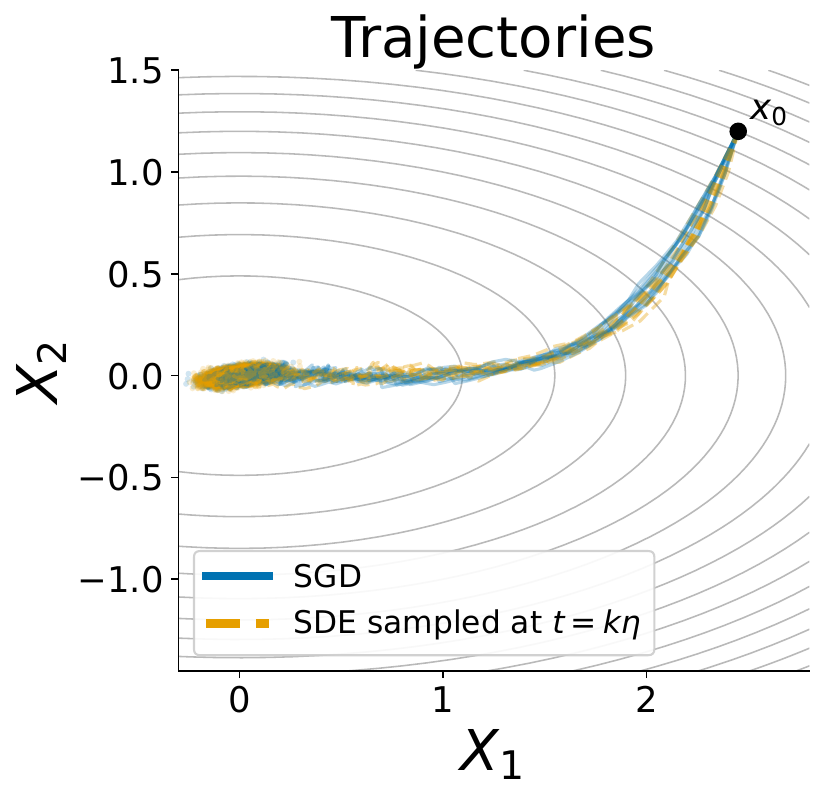} }}%
    \subfloat{{\includegraphics[width=0.55\linewidth]{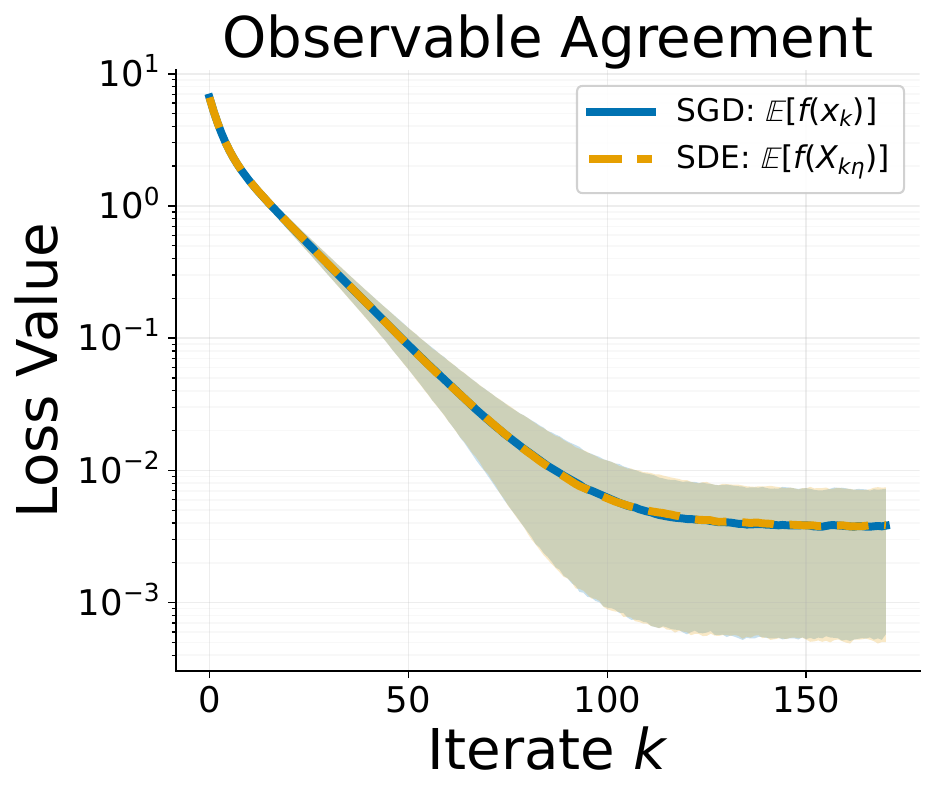} }} \\
\caption{Visual intuition for how the SDE associated with SGD tracks SGD. \textbf{Left:} sample trajectories of SGD and of its associated SDE, both initialized at the same point on a quadratic loss landscape. The paths are not intended to coincide one by one: each trajectory is driven by its own stochastic perturbations. Nevertheless, the two ensembles evolve through the same region of the landscape and generate closely aligned dynamics. \textbf{Right:} agreement at the level of an observable, here the loss value. The solid curve shows the empirical mean of $f(x_k)$ under SGD, while the dashed curve shows the empirical mean of $f(X_{k\eta})$ for the SDE sampled at the optimizer times $t=k\eta$; the shaded bands show the corresponding central empirical ranges. This illustrates the viewpoint adopted throughout the thesis: the SDE serves as a continuous-time model that tracks the optimizer both in its overall trajectory distribution and in relevant observables, while making the effective drift and diffusion explicit.
}    \label{intro:fig:tracking}%
\end{figure}

Analyzing modern optimizers directly in discrete time is difficult because the update rule combines several effects at once: stochastic sampling, extra-gradient steps, normalization, momentum, compression, clipping, and privacy noise. Continuous-time models do not remove these effects, but rather reorganize them into objects for which tools from It\^o calculus, stochastic approximation, and diffusion theory are available \citep{kushner2003stochastic,mao2007stochastic,karatzas2014brownian}. In particular, SDE approximations have been used to study the dynamics, generalization, and scaling behavior of stochastic optimization algorithms \citep{mandt2017stochastic,li2017stochastic,li2019stochastic,Li2021validity,Malladi2022AdamSDE}. This thesis uses the same philosophy as a systematic way of extracting mechanisms from optimizers whose discrete updates are otherwise hard to interpret. When the algorithm contains momentum, adaptive statistics, or other auxiliary variables, we first enlarge the state so that $x_k$ denotes the full collection of variables updated by the method. The goal is then to construct a continuous-time process $X_t$ whose evolution mimics the discrete trajectory at the rescaled times $t=\eta k$. Figure~\ref{intro:fig:tracking} illustrates this idea in the simplest case of SGD: the SDE is not meant to reproduce each stochastic path pointwise, but rather to track the optimizer at the level of trajectory distributions and observables over finite time horizons. To formalize this viewpoint, we will use SDEs of the form

\begin{equation}
  \diff X_t = b(X_t)\,\diff t + \sqrt{\eta}\,\sigma(X_t)\,\diff W_t.
  \label{eq:intro_generic_sde}
\end{equation}

Here $b$ is the drift, $\sigma$ is the diffusion matrix, $W_t$ is a Brownian motion, and $\eta$ is the learning rate. As a concrete example, the SDE of mini-batch SGD is
\begin{equation}
    \boxed{
    \diff X_t=-\nabla f(X_t)\,\diff t
    +\sqrt{\eta}\,\Sigma(X_t)^{1/2}\,\diff W_t,
    }
    \label{eq:sgd_sde_intro}
\end{equation}
where $\Sigma(X_t)$ is the covariance matrix of the mini-batch gradient noise, equivalently, the covariance of the mini-batch gradient estimator around the full gradient. This form is not merely a change of notation. In this baseline case, the drift is the gradient-flow direction, while the diffusion describes the scale and geometry of the stochastic fluctuations. As we will see throughout the thesis, modern optimizers modify these two objects in different ways: the drift can contain implicit regularization, adaptive bias, or curvature corrections, while the diffusion can encode mini-batch sampling, compression, privacy perturbations, or curvature-dependent noise.

\vspace{0.3cm}

This perspective builds on a substantial literature on continuous-time and SDE approximations of stochastic optimization \citep{mandt2017stochastic,li2017stochastic,li2019stochastic,orvieto2019continuous,Li2021validity}. The specific framework used in this thesis is weak approximation: for suitable test functions, i.e., observables, and over fixed time horizons, expectations under the discrete algorithm and under the SDE agree up to an error controlled by the learning rate \citep{mil1986weak,li2017stochastic,li2019stochastic}. Chapter~\ref{chap:background} reviews this framework and the working regularity assumptions.

\vspace{0.3cm}

Thus, throughout the thesis, an SDE is treated as a model of the optimizer, not as a universal replica of it. One should not expect a single model to preserve every property of the discrete-time algorithm. The relevant question is instead which aspect of the dynamics we are interested in studying, such as stability, asymptotic loss, or a hyperparameter scaling law. Therefore, the methodology has three steps:

\vspace{0.3cm}

\begin{enumerate}[leftmargin=2.2em]
  \item \textbf{derive} a continuous-time model of the discrete algorithm;
  \vspace{0.3cm}
  \item \textbf{read} the drift and diffusion to identify implicit regularizers, preconditioners, convergence bounds, stability conditions, and hyperparameter scaling laws;
  \vspace{0.3cm}
    \item \textbf{test} the resulting predictions on the original discrete optimizer, so that the conclusions are tested on the original algorithm rather than remaining statements about the continuous-time model alone.
\end{enumerate}
This derive--read--test pattern is the common rhythm behind all six technical chapters.

\vspace{0.3cm}

\begin{readerbox}[title={How to read the technical chapters}]
Each chapter starts from a concrete optimizer and ends with a prediction about its discrete behavior. The proofs and derivations live in the appendices, but the main text should be read for three signals: \textbf{what enters the drift}, \textbf{what enters the diffusion}, and \textbf{which insights are derived and then validated}. When a chapter departs from this pattern, as Chapter~\ref{chap:l0l1} does for stability, the departure is itself part of the thesis.
\end{readerbox}

\vspace{-0.5cm}

\section{Research questions}
\label{sec:intro_research_questions}

The thesis is organized around six research questions. Each question uses the same SDE viewpoint, but pushes it into a setting where a new mechanism becomes visible: first geometry, then adaptivity, and finally gradient compression.

\begin{takeawaybox}[title={Research question 1}]
\textbf{Which aspects of SAM's geometric bias and failure modes can we reveal?}
Sharpness-Aware Minimization (SAM) was introduced to improve generalization by favoring flatter solutions \citep{hochreiter1997flat,keskar2016large,foret2020sharpness}, and has since motivated a substantial line of work on sharpness-aware training \citep{kwon2021asam,andriushchenko2022towards,wen2022does,bartlett2022dynamics}. The mechanism by which its perturbation step changes the stochastic dynamics is subtle. This question asks whether the drift and diffusion of an SDE can explain both SAM's flat-region bias and the less favorable behavior it may exhibit near saddles.
\end{takeawaybox}

This first question studies how curvature changes the stochastic dynamics of a scalar minimization method. The next question keeps the same geometric lens, but moves to minimax problems, where the dynamics are no longer driven by a potential.

\begin{takeawaybox}[title={Research question 2}]
\textbf{How do extra-gradient and Hamiltonian-gradient corrections change stochastic minimax dynamics?}
Minimax optimization is governed by vector fields rather than by scalar potentials alone, as emphasized in variational-inequality and differentiable-game perspectives \citep{gidel2018variational,balduzzi2018mechanics}. Extra-gradient and Hamiltonian-gradient methods are designed to control rotational dynamics \citep{korpelevich1976extragradient,loizou2020stochastic}, and their stochastic behavior depends on how curvature enters the update. This question asks whether SDEs can separate implicit vector-field regularization from explicit curvature correction and turn the resulting speed--performance trade-off into a quantitative statement.
\end{takeawaybox}

Together, the first two questions form the geometric part of the thesis.
Once this is understood, the next source of structure is the adaptivity of the optimizer: modern methods often normalize or rescale the noisy gradient before using it.

\begin{takeawaybox}[title={Research question 3}]
\textbf{How do adaptive optimizers behave under large, heavy-tailed, or weight-decay-coupled noise?}
Adaptive methods such as Adam, AdamW, RMSprop, and SignSGD are central to modern training \citep{hinton2012rmsprop,kingma2014adam,loshchilov2018decoupled,bernstein2018signsgd}. Their empirical advantage is especially visible when gradients are noisy, irregular, or heavy-tailed, a regime that has received increasing attention in deep-learning optimization \citep{simsekli2019tailindex,gurbuzbalaban2021heavy,kunstner2024heavy}. This behavior is not captured by viewing noise only as a variance term. This question asks how sign operations, adaptive preconditioners, and decoupled weight decay change the impact of batch noise on the dynamics, and how this can be used to derive scaling laws for AdamW's hyperparameters.
\end{takeawaybox}

Having studied how adaptivity transforms mini-batch noise, the next step is to focus on a different source of stochasticity: one that does not come from sampling, but is imposed externally by a privacy constraint.

\begin{takeawaybox}[title={Research question 4}]
\textbf{How does privacy noise alter utility, tuning, and optimizer choice in differentially private training?}
Differential privacy changes optimization by adding noise whose magnitude is set by the privacy budget \citep{Dwork2014,Abadi2016}. This question asks how exogenous privacy noise interacts with adaptivity, how it changes the utility of SGD versus sign-based adaptive methods, and whether the optimal learning rate should move with the privacy budget or remain approximately transferable across privacy levels. It is also motivated by the practical difficulty of hyperparameter tuning under privacy constraints \citep{papernot2021hyperparameter} and by recent work on private adaptive optimization \citep{asi2021privateadaptive,tang2023dpadambcb}.
\end{takeawaybox}

The questions so far still concern optimizers training on single machines. The next step is distributed training, where the update is shaped by client averaging and communication constraints before it reaches the server.

\begin{takeawaybox}[title={Research question 5}]
\textbf{How does compression change the stochastic dynamics of distributed learning?}
Distributed training reduces wall-clock time but makes communication a bottleneck \citep{dean2012large,shamir2014distributed}. Compression reduces communication, yet it also changes the noise seen by the optimizer \citep{seide20141,alistarh2017qsgd,wen2017terngrad}. This question asks whether SDEs can separate how biased and unbiased compression schemes influence the dynamics and help derive scaling laws that leverage the distributed setting.
\end{takeawaybox}

Intrigued by this question, we then ask whether the same SDE methodology remains sufficient under more realistic assumptions. This leads to the final question.

\begin{takeawaybox}[title={Research question 6}]
\textbf{How should SDE models be modified to remain predictive under $(L_0,L_1)$-smoothness?}
Classical smoothness assumptions are often too restrictive for deep-learning losses. Recent work on generalized and $(L_0,L_1)$-smooth optimization studies settings in which curvature can grow with the gradient norm \citep{li2023convex,chen2023generalized,faw2023beyond,gorbunov2024methods,wang2024provable}. Under these conditions, stability depends on the interaction of stepsize, noise, compression, and normalization. This question asks when classical first- or second-order SDEs cease to be faithful for stability prediction, and how to build SDEs that preserve the relevant discrete-time stability threshold.
\end{takeawaybox}

The first five questions ask what SDEs reveal about particular optimizer mechanisms. The sixth asks a different question: when is the standard SDE methodology itself insufficient, and how should it be enhanced?

\section{The argument of the thesis}
\label{sec:intro_argument}

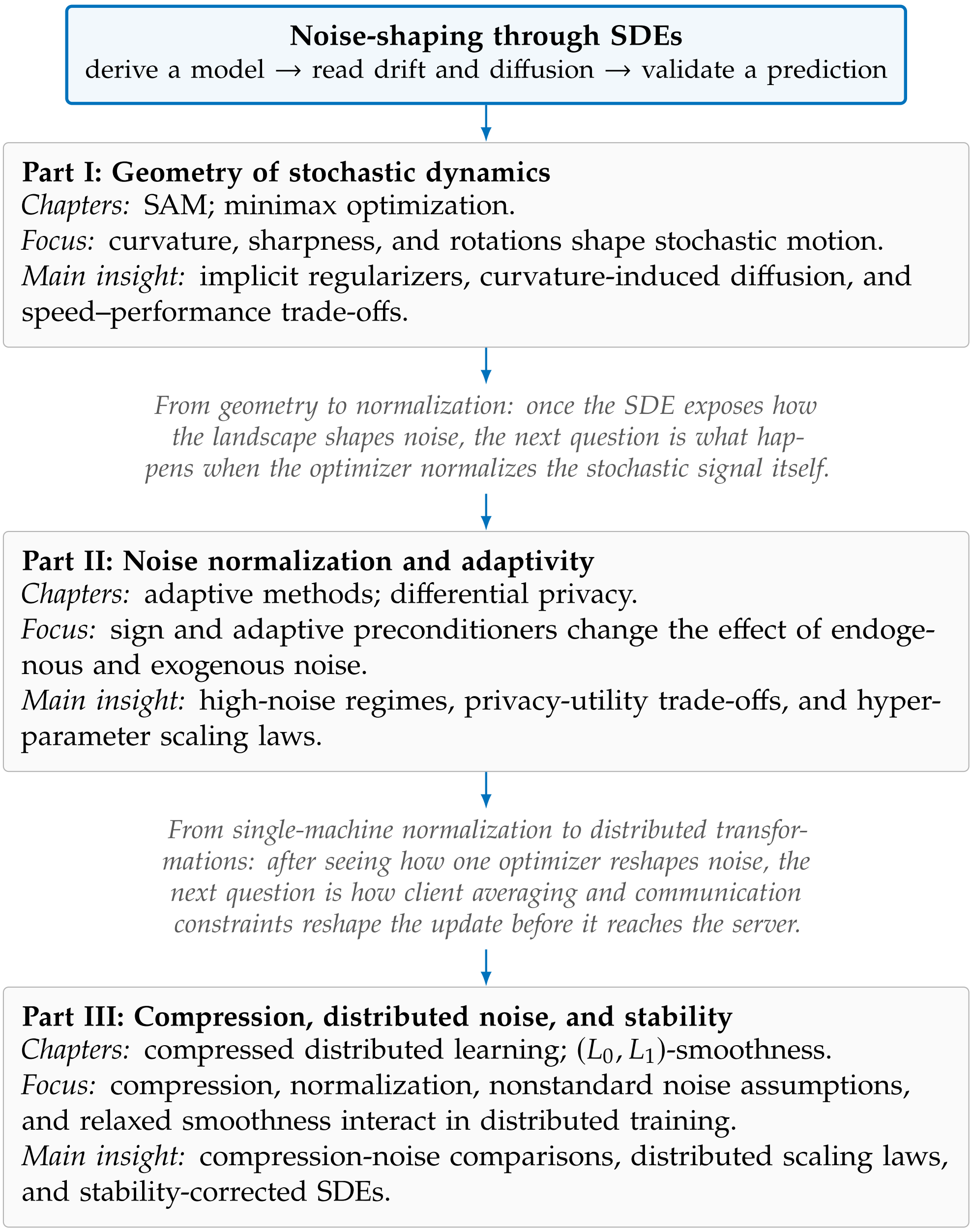
\begin{figure}[h!]
\centering
\begin{tikzpicture}[
  root/.style={draw=thesisblue, rounded corners=2pt, very thick, align=center,
    text width=0.76\textwidth, inner sep=7pt, fill=thesisblue!5},
  partbox/.style={draw=black!30, rounded corners=2pt, align=left,
    text width=0.88\textwidth, inner sep=7pt, fill=black!2},
  hinge/.style={align=center, text width=0.78\textwidth,
    font=\small\itshape\color{black!65}},
  arrow/.style={-{Latex[length=2mm]}, thesisblue, thick},
  node distance=5mm
]
\node[root] (root) {\textbf{Noise-shaping through SDEs}\\[-0.2ex]
\small derive a model $\rightarrow$ read drift and diffusion $\rightarrow$ validate a prediction};

\node[partbox, below=of root] (p1) {\textbf{Part I: Geometry of stochastic dynamics}\\[-0.2ex]
\emph{Chapters:} SAM; minimax optimization.\\
\emph{Focus:} curvature, sharpness, and rotations shape stochastic motion.\\
\emph{Main insight:} implicit regularizers, curvature-induced diffusion, and speed--performance trade-offs.};

\node[hinge, below=of p1] (h1) {From geometry to normalization: once the SDE exposes how the landscape shapes noise, the next question is what happens when the optimizer normalizes the stochastic signal itself.};

\node[partbox, below=of h1] (p2) {\textbf{Part II: Noise normalization and adaptivity}\\[-0.2ex]
\emph{Chapters:} adaptive methods; differential privacy.\\
\emph{Focus:} sign and adaptive preconditioners change the effect of endogenous and exogenous noise.\\
\emph{Main insight:} high-noise regimes, privacy-utility trade-offs, and hyperparameter scaling laws.};

\node[hinge, below=of p2] (h2) {From single-machine normalization to distributed transformations: after seeing how one optimizer reshapes noise, the next question is how client averaging and communication constraints reshape the update before it reaches the server.};

\node[partbox, below=of h2] (p3) {\textbf{Part III: Compression, distributed noise, and stability}\\[-0.2ex]
\emph{Chapters:} compressed distributed learning; $(L_0,L_1)$-smoothness.\\
\emph{Focus:} compression, normalization, nonstandard noise assumptions, and relaxed smoothness interact in distributed training.\\
\emph{Main insight:} compression-noise comparisons, distributed scaling laws, and stability-corrected SDEs.};

\draw[arrow] (root) -- (p1);
\draw[arrow] (p1) -- (h1);
\draw[arrow] (h1) -- (p2);
\draw[arrow] (p2) -- (h2);
\draw[arrow] (h2) -- (p3);
\end{tikzpicture}
\caption{A reading map of the thesis. The same derive--read--test pattern is used throughout, but the mechanism exposed by the SDE changes from geometry, to adaptivity, to distributed compression and stability.}
\label{fig:thesis-map}
\end{figure}

The chapters are arranged in three parts that make visible a progression in how noise is transformed by modern optimizers: first through curvature and geometry, then through adaptive normalization, and finally through compression and stability constraints. Figure~\ref{fig:thesis-map} serves as a guiding map throughout the thesis.

\paragraph{Part~\ref{part:geometry}: geometry of stochastic dynamics.} The first part studies algorithms whose behavior is shaped by curvature. In Chapter~\ref{chap:sam}, the perturbation step of SAM is translated into an SDE whose drift contains an implicit gradient-norm regularization and whose diffusion is Hessian-dependent in the mini-batch regime. This explains why sharp regions are dynamically disfavored and why SAM can also be attracted to or slow to escape from saddle points in the regimes identified by the analysis. Chapter~\ref{chap:minimax} moves from minimization to minimax optimization, where the geometry is not purely potential. The SDEs for SGDA, SEG, and SHGD make visible how extra-gradient and Hamiltonian-gradient corrections modify the underlying vector field, producing explicit comparisons on bilinear and generalized games.

\paragraph{Part~\ref{part:adaptivity}: noise normalization and adaptivity.} The second part studies adaptive methods in two noise regimes. Chapter~\ref{chap:adaptive} derives SDEs for SignSGD, RMSprop(W), and Adam(W). The resulting dynamics show that adaptive methods do not simply tolerate noise better or worse than SGD; adaptivity changes the way noise impacts the dynamics. High noise slows the effective drift, but the asymptotic loss is less sensitive to the noise scale, and decoupled weight decay stabilizes AdamW and RMSpropW in the local high-noise regimes studied. Chapter~\ref{chap:dp} then places the same adaptive mechanism under an exogenous noise injection. Privacy noise is not an incidental byproduct of sampling or compression: its magnitude is mandated by the privacy budget. The chapter, therefore, tests how adaptivity changes privacy-utility trade-offs and hyperparameter transfer across values of the privacy budget $\varepsilon$.

\paragraph{Part~\ref{part:compression}: compression, distributed noise, and stability.} The third part studies what happens when noise is transformed by compression techniques in a distributed learning setting. Chapter~\ref{chap:compression} applies the SDE lens to distributed learning, separating the contributions of mini-batch noise, client averaging, and compression noise. This explains why unbiased compression can be fragile in large-variance regimes, while sign compression remains robust in heavy-tailed settings. Finally, Chapter~\ref{chap:l0l1} expands the analyses to cover more general batch-noise assumptions and more realistic smoothness assumptions. This is the pivot point of the thesis, because it asks whether the SDE methodology itself must change when the phenomenon under analysis is stability. The answer is affirmative: for stability prediction under $(L_0,L_1)$-smoothness, we need stability-corrected SDEs in which update normalization appears as a quantitative stability condition.

Across these parts, the same pattern recurs. The drift encodes implicit regularization, preconditioning, adaptive bias, or stability correction. The diffusion encodes how noise is amplified, compressed, or injected for privacy. Their interaction yields powerful insights ranging from convergence bounds to scaling laws: for AdamW and RMSpropW across learning rate, batch size, momentum parameters, and decoupled weight decay; for DP-SGD and DP-SignSGD across privacy budgets; and for DCSGD and DSignSGD across learning rate, batch size, compression rate, and number of clients. This is the sense in which the thesis is unified. It does not present one theorem for all optimizers, but one way of interrogating optimizers whose behavior is shaped by noise.

\section{Contributions and scope}
\label{sec:intro_contributions_scope}

The contributions of the thesis can be read at three levels.

First, the thesis derives new continuous-time models for a broad class of modern optimizers: SAM and its variants, stochastic minimax methods, SignSGD, RMSprop(W), Adam(W), private variants of SGD and SignSGD, distributed compressed methods, and stability-corrected models under $(L_0,L_1)$-smoothness. These models are formally derived as weak approximations of the discrete algorithms.

Second, the thesis identifies the mechanisms encoded by these models. It identifies how SAM encodes a flatness bias in drift and diffusion; how SEG and SHGD place curvature in different components of minimax dynamics, how sign-based and adaptive methods change the impact of endogenous or exogenous gradient noise; how unbiased and sign compression affect distributed stochastic dynamics differently, and why normalization becomes a natural stability condition under $(L_0,L_1)$-smoothness.

Third, the thesis turns these mechanisms into quantitative predictions for the original optimizers. Several chapters turn SDE-level quantities into explicit scaling laws for hyperparameters. These are not presented as universal prescriptions, but they are tested across a range of architectures, including MLPs, CNNs, ResNets, ViTs, and a Pythia-like 160M-parameter language model.

Finally, the thesis does not claim that SDEs solve modern optimization, nor that they replace discrete-time analysis. It claims that, when the phenomenon of interest is controlled by the interaction of update rules and noise, an SDE often gives a powerful angle: detailed enough to produce quantitative predictions, simple enough to expose the mechanism, and transparent enough to show where the model may fail. The SDEs are not the endpoint of our analyses: They are a tool for extracting insights that we applied to the discrete optimizer.

\section{Methodological Related Work and Positioning}
\label{sec:related_work_background}

The preceding sections have introduced the framework used in the thesis, the research questions, and the main contributions. Before moving to the technical parts, this section positions the methodological perspective of the thesis within the literature as it reviews the common methodological lineage shared by the chapters.

\paragraph{Stochastic approximation and the ODE method.} A classical approach is to study noisy iterative algorithms through stochastic approximation and the ODE method \citep{robbins1951stochastic,kushner2003stochastic,ljung2012stochastic}. In that viewpoint, one interpolates the discrete iterates and shows that, as the stepsize vanishes or decreases, the interpolation tracks the flow generated by the mean vector field, which explains why gradient-based algorithms often have meaningful continuous-time limits. Unfortunately, the limiting ODE suppresses the finite-learning-rate noise that is central in this thesis.

\paragraph{Continuous-time models for optimization.}
Continuous-time models in the form of ordinary and stochastic differential equations are classical tools for studying optimization algorithms; see, for example, \citet{kushner2003stochastic,helmke1994optimization}.  In machine learning, they have attracted renewed interest as a way to understand both deterministic and stochastic methods. For instance, \citet{Su2014nesterov} derived a second-order ODE for Nesterov's accelerated gradient, while ODE-based analyses have also been used to study SAM \citep{wen2022does,andriushchenko2022towards} and minimax algorithms \citep{ryu2019ode,lu2022sr,chavdarova2021last,hsieh2021limits}.  Work on momentum and shadowing further emphasizes that continuous time can clarify mechanisms but that its relationship with the discrete algorithm must be specified carefully \citep{orvieto2019continuous,orvieto2019shadowing}.  A thesis-level treatment by \citet{orvieto2023thesis} is also useful as a model for separating the main continuous-time narrative from the mathematical prerequisites on ODEs and SDEs.

\paragraph{Rigorous SDE approximations and stochastic modified equations.} The rigorous weak approximation framework for stochastic gradient algorithms was developed by \citet{li2017stochastic,li2019stochastic}, building on weak approximation theory for numerical schemes of SDEs \citep{mil1986weak}.  The earlier work of \citet{li2017stochastic} introduced stochastic modified equations as weak SDE approximations of stochastic gradient algorithms and used the continuous-time formulation to motivate adaptive hyperparameter policies.  The latter mathematical-foundations paper \citep{li2019stochastic} gives the finite-time weak approximation results, including first- and higher-order SMEs for SGD, momentum SGD, and stochastic Nesterov acceleration.  This framework is the main mathematical template for Chapter~\ref{chap:background} and for the SDE derivations throughout the thesis.

Subsequent work has derived SDE approximations for SGD and related methods \citep{Li2021validity}, ASGD \citep{an2020stochastic}, and adaptive methods such as RMSprop and Adam \citep{Malladi2022AdamSDE}.  More recent work has extended SDE techniques to SAM and its variants \citep{compagnoni2023sde}, adaptive and sign-based methods \citep{compagnoni2025adaptive}, minimax algorithms \citep{compagnoni2024sde}, distributed and compressed methods \citep{compagnoni2025unbiased}, differential privacy \citep{compagnoni2026adaptive}, and optimization under $(L_0,L_1)$-smoothness \citep{compagnoni2025on,compagnoni2026interaction}.

\paragraph{What SDE models are used for.} SDEs are useful not only as approximations, but also as analysis and design tools.  One line of work uses stochastic-control ideas to select learning rates or batch sizes \citep{li2017stochastic,li2019stochastic,zhao2022batch}.  Another uses SDEs to derive scaling laws relating hyperparameters to batch size and other noise sources \citep{jastrzkebski2017three,Malladi2022AdamSDE,compagnoni2025adaptive,compagnoni2025unbiased}. A third uses stochastic calculus to obtain convergence bounds, stationary approximations, and Lyapunov-style stability arguments for the loss dynamics \citep{orvieto2019continuous,compagnoni2023sde,compagnoni2024sde,compagnoni2025on,compagnoni2025adaptive,compagnoni2026interaction,forzo2026diffusion}. Related non-Gaussian models, including L\'evy-driven SDEs \citep{zhou2020towards} and fractional Brownian formulations \citep{lucchi2022fractional}, can capture phenomena beyond Brownian diffusion, but they typically require more specialized assumptions or provide different kinds of approximation guarantees.

Taken together, these works show that continuous-time and stochastic differential models are now a well-established and increasingly influential toolkit for studying stochastic optimization. They provide tools for analyzing optimizer dynamics, stationary behavior, scaling laws, stability, and the interaction between noise and algorithmic design. This thesis contributes to this literature by extending the SDE perspective to sharpness-aware methods, stochastic minimax optimization, adaptive and private training, distributed compression, and stability under relaxed smoothness assumptions. Chapter~\ref{chap:background} now turns this methodological positioning into the concrete toolkit used throughout the thesis.

\section{Organization}
\label{sec:intro_organization}

The present chapter introduced the noise-shaping viewpoint of the thesis, the research questions, the structure of the argument, the main contributions, and the methodological related work. Chapter~\ref{chap:background} introduces the weak approximation framework, the notation used throughout the thesis, and a worked derivation of the SDE of SGD. Part~\ref{part:geometry} contains the chapters on SAM and minimax optimization. Part~\ref{part:adaptivity} contains the chapters on adaptive methods and differential privacy. Part~\ref{part:compression} contains the chapters on distributed compression and $(L_0,L_1)$-smoothness. Chapter~\ref{chap:conclusion} returns to the six research questions, extracts the cross-cutting lessons, and discusses limitations and future directions. The appendices contain the technical proofs, extended derivations, and additional experiments supporting the main text.

The code accompanying this thesis, including illustrative numerical
experiments and examples from the individual chapters, is publicly
available at \url{https://github.com/eneamc/Code_PhD_Thesis}.


\chapter*{List of Publications}
\addcontentsline{toc}{chapter}{List of Publications}

This PhD thesis discusses the content of the following six publications, which are listed below in chronological order.

\begin{enumerate}[leftmargin=*]

\item \textbf{An SDE for Modeling SAM: Theory and Insights}

\textbf{Enea Monzio Compagnoni}, Luca Biggio, Antonio Orvieto, Frank Norbert Proske, Hans Kersting, and Aurelien Lucchi.

Published in the \emph{Proceedings of the 40th International Conference on Machine Learning (ICML)}, 2023.

\textbf{Abstract.} We study the SAM (Sharpness-Aware Minimization) optimizer, which has recently attracted a lot of interest due to its increased performance over more classical variants of stochastic gradient descent. Our main contribution is the derivation of continuous-time models (in the form of SDEs) for SAM and two of its variants, both for the full-batch and mini-batch settings. We demonstrate that these SDEs are rigorous approximations of the real discrete-time algorithms (in a weak sense, scaling linearly with the learning rate). Using these models, we then offer an explanation of why SAM prefers flat minima over sharp ones by showing that it minimizes an implicitly regularized loss with a Hessian-dependent noise structure. Finally, we prove that SAM is attracted to saddle points under some realistic conditions. Our theoretical results are supported by detailed experiments.

\item \textbf{SDEs for Minimax Optimization}

\textbf{Enea Monzio Compagnoni}, Antonio Orvieto, Hans Kersting, Frank Norbert Proske, and Aurelien Lucchi.

Published in the \emph{Proceedings of the 27th International Conference on Artificial Intelligence and Statistics (AISTATS)}, 2024.

\textbf{Abstract.} Minimax optimization problems have attracted a lot of attention over the past few years, with applications ranging from economics to machine learning. While advanced optimization methods exist for such problems, characterizing their dynamics in stochastic scenarios remains notably challenging. In this paper, we pioneer the use of stochastic differential equations (SDEs) to analyze and compare minimax optimizers. Our SDE models for Stochastic Gradient Descent-Ascent, Stochastic Extragradient, and Stochastic Hamiltonian Gradient Descent are provable approximations of their algorithmic counterparts, clearly showcasing the interplay between hyperparameters, implicit regularization, and implicit curvature-induced noise. This perspective also allows for a unified and simplified analysis strategy based on the principles of It\^o calculus. Finally, our approach facilitates the derivation of convergence conditions and closed-form solutions for the dynamics in simplified settings, unveiling further insights into the behavior of different optimizers.

\item \textbf{Adaptive Methods through the Lens of SDEs: Theoretical Insights on the Role of Noise}

\textbf{Enea Monzio Compagnoni}, Tianlin Liu, Rustem Islamov, Frank Norbert Proske, Antonio Orvieto, and Aurelien Lucchi.

Published in the \emph{Proceedings of the 13th International Conference on Learning Representations (ICLR)}, 2025.

\textbf{Abstract.} Despite the vast empirical evidence supporting the efficacy of adaptive optimization methods in deep learning, their theoretical understanding is far from complete. This work introduces novel SDEs for commonly used adaptive optimizers: SignSGD, RMSprop(W), and Adam(W). These SDEs offer a quantitatively accurate description of these optimizers and help illuminate an intricate relationship between adaptivity, gradient noise, and curvature. Our novel analysis of SignSGD highlights a noteworthy and precise contrast to SGD in terms of convergence speed, stationary distribution, and robustness to heavy-tailed noise. We extend this analysis to AdamW and RMSpropW, for which we observe that the role of noise is much more complex. Crucially, we support our theoretical analysis with experimental evidence by verifying our insights: this includes numerically integrating our SDEs using Euler-Maruyama discretization on various neural network architectures such as MLPs, CNNs, ResNets, and Transformers. Our SDEs accurately track the behavior of the respective optimizers, especially when compared to previous SDEs derived for Adam and RMSprop. We believe our approach can provide valuable insights into best training practices and novel scaling laws.

\item \textbf{Unbiased and Sign Compression in Distributed Learning: Comparing Noise Resilience via SDEs}

\textbf{Enea Monzio Compagnoni}, Rustem Islamov, Frank Norbert Proske, and Aurelien Lucchi.

Published in the \emph{Proceedings of the 28th International Conference on Artificial Intelligence and Statistics (AISTATS)}, 2025. Selected for an \textbf{oral presentation}.

\textbf{Abstract.} Distributed methods are essential for handling machine learning pipelines comprising large-scale models and datasets. However, their benefits often come at the cost of increased communication overhead between the central server and clients, which can become the main bottleneck, making training costly or even unfeasible in such systems. Compression methods such as quantization and sparsification can alleviate this issue. Still, their robustness to large and heavy-tailed gradient noise, a phenomenon sometimes observed in language modeling, remains poorly understood. This work addresses this gap by analyzing Distributed Compressed SGD (DCSGD) and Distributed SignSGD (DSignSGD) using stochastic differential equations (SDEs). Our results show that DCSGD with unbiased compression is more vulnerable to noise in stochastic gradients, while DSignSGD remains robust, even under large and heavy-tailed noise. Additionally, we propose new scaling laws for hyperparameter tuning to mitigate performance degradation due to compression. These findings are empirically validated across multiple deep learning architectures and datasets, providing practical recommendations for distributed optimization.

\item \textbf{Adaptive Methods Are Preferable in High-Privacy Settings: An SDE Perspective}

\textbf{Enea Monzio Compagnoni}, Alessandro Stanghellini, Rustem Islamov, Aurelien Lucchi, and Anastasiia Koloskova.

Published as a poster at the \emph{14th International Conference on Learning Representations (ICLR)}, 2026.

\textbf{Abstract.} Differential Privacy (DP) is becoming central to large-scale training as privacy regulations tighten. We revisit how DP noise interacts with \emph{adaptivity} in optimization through the lens of \emph{stochastic differential equations}, providing the first SDE-based analysis of private optimizers. Focusing on \emph{DP-SGD} and \emph{DP-SignSGD} under per-example clipping, we show a sharp contrast under fixed hyperparameters: \emph{DP-SGD} converges at a Privacy-Utility Trade-Off of $\mathcal{O}(1/\varepsilon^2)$ with speed independent of $\varepsilon$, while \emph{DP-SignSGD} converges at a speed \emph{linear} in $\varepsilon$ with a $\mathcal{O}(1/\varepsilon)$ trade-off, dominating in high-privacy or large batch noise regimes. By contrast, under optimal learning rates, both methods achieve comparable theoretical asymptotic performance; however, the optimal learning rate of \emph{DP-SGD} scales linearly with $\varepsilon$, while that of \emph{DP-SignSGD} is essentially $\varepsilon$-independent. This makes adaptive methods far more practical, as their hyperparameters transfer across privacy levels with little or no re-tuning. Empirical results confirm our theory across training and test metrics, and empirically extend from \emph{DP-SignSGD} to \emph{DP-Adam}.

\item \textbf{On the Interaction of Batch Noise, Adaptivity, and Compression under $(L_0,L_1)$-Smoothness: An SDE Approach}

\textbf{Enea Monzio Compagnoni}, Rustem Islamov, Frank Norbert Proske, Aurelien Lucchi, Antonio Orvieto, and Eduard Gorbunov.

Published in the \emph{Proceedings of the 43rd International Conference on Machine Learning (ICML)}, 2026.

\textbf{Abstract.} Understanding the dynamics of distributed stochastic optimization requires accounting for several major factors that affect convergence, such as gradient noise, communication compression, and the use of adaptive update rules. While each factor has been studied in isolation, their joint effect under realistic assumptions remains poorly understood. In this work, we develop a unified theoretical framework for Distributed Compressed SGD (DCSGD) and its sign variant Distributed SignSGD (DSignSGD) under the recently introduced $(L_0,L_1)$-smoothness condition. Our analysis leverages stochastic differential equations (SDEs), and we show that while standard first-order SDEs might lead to misleading conclusions, including higher-order terms helps capture the fine-grained interaction between learning rates, gradient noise, compression, and the geometry of the loss landscape. These tools allow us to inspect the dynamics under general gradient noise assumptions, including heavy-tailed and affine-variance regimes, which extend beyond the classical bounded-variance setting. Our results show that normalizing the updates of DCSGD emerges as a natural condition for stability, with the degree of normalization precisely determined by the gradient noise structure, the landscape's regularity, and the compression rate. In contrast, our model predicts that DSignSGD converges even under heavy-tailed noise with standard learning rate schedules, a finding that we empirically verify. Together, these findings offer both new theoretical insights and practical guidance for designing stable and robust distributed learning algorithms.

\end{enumerate}

During my PhD, I also contributed to other projects that are outside the scope of this thesis, and will not be discussed. These projects resulted in the following publications.

\begin{enumerate}[leftmargin=*]

\item \textbf{On the Effectiveness of Randomized Signatures as Reservoir for Learning Rough Dynamics}

\textbf{Enea Monzio Compagnoni}, Anna Scampicchio, Luca Biggio, Antonio Orvieto, Thomas Hofmann, and Josef Teichmann.

Published in the \emph{Proceedings of the International Joint Conference on Neural Networks (IJCNN)}, 2023.

\item \textbf{Risk Sharing with Deep Neural Networks}

Matteo Burzoni, Alessandro Doldi, and \textbf{Enea Monzio Compagnoni}.

Published in \emph{Quantitative Finance}, 2024.

\end{enumerate}

\chapter{Background: The SDE Toolkit for Stochastic Optimization}
\label{chap:background}

\section{What this chapter provides}
\label{sec:background-reader-contract}

This chapter introduces the mathematical language used throughout the thesis.  The later chapters study different algorithms---sharpness-aware minimization, minimax methods, adaptive optimizers, differentially private training, compressed distributed methods, and stability-aware models under $(L_0,L_1)$-smoothness---but they share a common modeling principle: start from a discrete stochastic update, construct a continuous-time stochastic process whose drift and diffusion expose the effective deterministic and stochastic forces induced by the algorithm, and then use this representation to derive mechanisms, stability conditions, or scaling laws. This viewpoint builds on the classical stochastic-approximation and ODE-method literature \citep{robbins1951stochastic,kushner2003stochastic,ljung2012stochastic}, and on the stochastic-modified-equation framework for stochastic optimization \citep{li2017stochastic,li2019stochastic}.

The formal stochastic-calculus material---filtered probability spaces, Brownian motion, stochastic integrals, It\^o processes, It\^o's lemma, generators, well-posedness of SDEs, Euler-Maruyama discretization, and the weak approximation/moment-matching theorem---is collected in Appendix~\ref{app:stoc_calculus}. Here, the focus is more practical: what is an SDE, why does SGD naturally lead to one, what does it mean for the SDE to approximate an optimizer, and what information can be extracted from the model.

The chapter proceeds as follows. Section~\ref{sec:background-setup} introduces the optimization notation and the discrete update rules used throughout the thesis. Section~\ref{sec:background-discrete-to-continuous} explains how these discrete algorithms are related to continuous-time models. Section~\ref{sec:background-laws-and-sdes} introduces the probabilistic viewpoint needed to compare stochastic optimization dynamics through their laws and observables. Section~\ref{sec:background-ito-tools} recalls the basic It\^o tools used to read an optimizer SDE through the evolution of observables. Section~\ref{sec:background-sgd-sde-intuition} derives the classical mini-batch SGD SDE and uses it to illustrate how SDEs lead to quantitative predictions. Section~\ref{sec:background-scaling-laws} explains how such predictions motivate observable-preserving scaling laws. Section~\ref{sec:weak-approx} formalizes weak approximation and its test-function viewpoint, building on the weak numerical approximation theory of \citet{mil1986weak}. Section~\ref{sec:moment-matching} explains how moment matching leads to stochastic modified equations and how this construction is used in the thesis. Finally, Section~\ref{sec:limits_weak_approx_background} discusses the limitations of this methodology and explains why Chapter~\ref{chap:l0l1} modifies it when stability is the phenomenon of interest.

\section{Stochastic Optimizers and Mini-Batch Noise}
\label{sec:background-setup}

\paragraph{Empirical risk minimization.} Unless stated otherwise, the thesis studies empirical risk minimization,
\begin{equation}
    \min_{x\in\R^d} f(x):=\frac{1}{N}\sum_{i=1}^N f_i(x),
    \label{eq:erm_background}
\end{equation}
where $x\in\R^d$ is the parameter vector, $N$ is the dataset size, and $f_i:\R^d\to\R$ is the loss associated with the $i$-th sample. Whenever gradients are used, the corresponding functions are assumed to be differentiable; whenever Hessians are used, the corresponding functions are assumed to be twice differentiable.

\paragraph{Gradient descent and stochastic gradient descent.} The full-batch reference method is gradient descent,
\begin{equation}
    x_{k+1}=x_k-\eta\nabla f(x_k).
    \label{eq:gd_background}
\end{equation}
In large-scale learning, the full gradient is often replaced by a mini-batch estimate. At iteration $k$, a mini-batch $\gamma_k$ of size $B$ is sampled from $\{1,\ldots,N\}$ and the algorithm uses
\begin{equation}
    \nabla f_{\gamma_k}(x)
    =\frac{1}{|\gamma_k|}\sum_{i\in\gamma_k}\nabla f_i(x).
    \label{eq:mini-batch_gradient_background}
\end{equation}
The corresponding mini-batch stochastic gradient descent update, known as SGD, is
\begin{equation}
    x_{k+1}=x_k-\eta\nabla f_{\gamma_k}(x_k).
    \label{eq:sgd_background}
\end{equation}
Unless stated otherwise, batches are sampled uniformly with replacement. Then
\begin{equation}
    \E[\nabla f_\gamma(x)]=\nabla f(x),
\end{equation}
where $\E$ denotes expectation over the randomness made explicit by the context. Thus, SGD has the same average descent direction as gradient descent, but each step also contains mini-batch noise. We denote the covariance of the mini-batch gradient estimator by
\begin{equation}
    \Sigma(x)
    =\E\!\left[
        \bigl(\nabla f_\gamma(x)-\nabla f(x)\bigr)
        \bigl(\nabla f_\gamma(x)-\nabla f(x)\bigr)^\top
      \right] \in \R^{d\times d}.
    \label{eq:sgd_covariance_background}
\end{equation}
Here $\Sigma$ already includes the dependence on the batch size. For example, under independent sampling, it scales like $1/B$ relative to the covariance of a single-sample gradient.

\paragraph{Minimax convention.} Chapter~\ref{chap:minimax} replaces \eqref{eq:erm_background} by a minimax problem on variables $z=(x,y)$ and uses the vector field
\begin{equation}
    F(z)=\bigl(\nabla_x f(z),-\nabla_y f(z)\bigr),
    \label{eq:minimax_vector_field_background}
\end{equation}
so that descent-ascent methods can be written as stochastic recursions driven by $F$ rather than by a single gradient field.

\paragraph{A generic update template.} After augmenting the state with auxiliary variables when needed, the algorithms studied in the thesis can be written abstractly as
\begin{equation}
    u_{k+1}=u_k+\eta\Phi(u_k,\xi_k),
    \label{eq:generic_update_background}
\end{equation}
where $u_k\in\R^p$ is the full algorithmic state, $\eta>0$ is the base stepsize, $\xi_k\in\mathcal Z$ collects the randomness at iteration $k$, and
\[
    \Phi:\R^p\times\mathcal Z \to\R^p
\]
is the algorithm-specific update map. The dimension $p$ may be equal to $d$, as for plain SGD, or larger when the state contains momentum buffers, adaptive moments, client states, clipping variables, or other auxiliary quantities. The purpose of \eqref{eq:generic_update_background} is not to hide algorithmic differences, but to emphasize that all SDE derivations start from the same object: the one-step stochastic increment.

\section{From Discrete Updates to Continuous-Time Models}
\label{sec:background-discrete-to-continuous}

\paragraph{Gradient descent as a discretized ODE.} Consider first a deterministic objective $f:\R^d\to\R$ and gradient descent with stepsize $\eta>0$,
\begin{equation}
    x_{k+1}=x_k-\eta\nabla f(x_k).
    \label{eq:gd_update_background}
\end{equation}
Introduce the continuous time variable $t=k\eta$. Then \eqref{eq:gd_update_background} is the explicit Euler discretization of the gradient-flow ODE
\begin{equation}
    d X_t=-\nabla f(X_t) dt.
    \label{eq:gradient_flow_background}
\end{equation}
This elementary observation is the first reason continuous time is useful in optimization. The ODE removes iteration-by-iteration bookkeeping and exposes the main deterministic force: the negative gradient. Many qualitative facts about descent, curvature, Lyapunov functions, and convergence become easier to see at the ODE level \citep{orvieto2023thesis}. More broadly, continuous-time models in the form of ODEs and SDEs are classical tools for studying optimization algorithms \citep{kushner2003stochastic,helmke1994optimization}. In machine learning, related ODE models have been used to study accelerated methods \citep{Su2014nesterov}, SAM \citep{wen2022does,andriushchenko2022towards}, minimax algorithms \citep{ryu2019ode,lu2022sr,chavdarova2021last,hsieh2021limits}, and momentum/shadowing phenomena \citep{orvieto2019continuous,orvieto2019shadowing}.

\paragraph{In the stochastic regime, we need more.} For gradient descent, the deterministic update and the ODE carry essentially the same information in two different languages: discrete time versus continuous time. The moment one replaces the full gradient by a stochastic gradient, however, there is more to model than the mean force. The difference between the mini-batch gradient and the full gradient is the mini-batch gradient noise. Stochastic gradient descent uses
\begin{equation}
    \nabla f_\gamma(x)=\nabla f(x)+\xi(x,\gamma),
    \qquad
    \E[\xi(x,\gamma)]=0,
    \label{eq:gradient_noise_decomposition_background}
\end{equation}
where $\xi(x,\gamma):=\nabla f_\gamma(x)-\nabla f(x)$ is random through the sampled mini-batch $\gamma$. Hence
\begin{equation}
    x_{k+1}=x_k-\eta\nabla f(x_k)-\eta\xi(x_k,\gamma_k).
    \label{eq:sgd_as_gradient_plus_noise_background}
\end{equation}
The first term is the deterministic gradient-flow force. The second term is random and has a finite-step effect whenever $\eta>0$. The zero-stepsize limit suppresses this randomness and returns the gradient-flow ODE, but many phenomena studied in this thesis are precisely finite-learning-rate phenomena: stationary variance, noise--curvature interaction, compression variance, privacy noise, and scaling laws. To keep these effects visible, the continuous-time model must clearly include a stochastic term. Our guiding question is:
\begin{quote}
    \textit{Can we build a continuous-time random process whose ``law'' has the same finite-time statistics as the discrete optimizer, up to some error?}
\end{quote}
Weak approximation, introduced in Section~\ref{sec:weak-approx}, is the formal answer used in this thesis.

\section{Laws, Brownian Motion, and SDEs}
\label{sec:background-laws-and-sdes}

This section introduces the basic intuition behind SDEs: laws, Brownian motion, and SDEs.  Formal definitions are collected in Appendix~\ref{app:brownian_motion} and Appendix~\ref{app:sde}.

\paragraph{A law is a distribution of possible states.} For a stochastic optimizer, $x_k$ is random. At the most basic level, an SDE models the optimizer if the distribution of $X_{k\eta}$ resembles the distribution of $x_k$ for the quantities we care about. In high dimensions, one rarely compares probability densities pointwise.  Instead, one compares expectations of observables $g:\R^d\to\R$, such as
\begin{equation}
    g(x)=x_i,
    \qquad
    g(x)=x_ix_j,
    \qquad
    g(x)=f(x),
    \qquad
    g(x)=\|x-x^\star\|^2.
\end{equation}
If $\E g(x_k)$ and $\E g(X_{k\eta})$ are close for a sufficiently rich class of $g$, then the optimizer and the SDE are close in a weak, distributional sense.

\begin{figure}
    \centering
\includegraphics[width=0.99\linewidth]{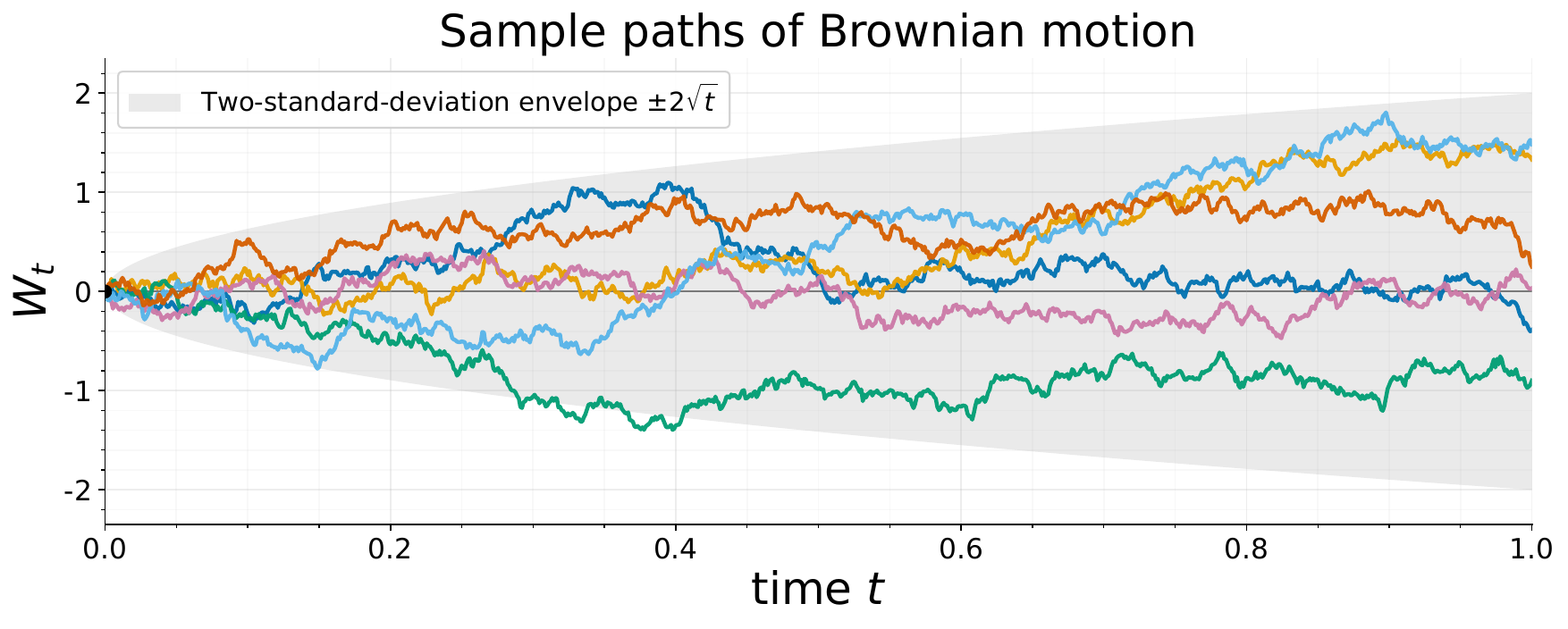}
\caption{
Sample paths of one-dimensional Brownian motion. The shaded region shows the pointwise two-standard-deviation band $\pm 2\sqrt{t}$, reflecting that $W_t$ has standard deviation $\sqrt{t}$ at each fixed time $t$.
} \label{back:fig:BM}
\end{figure}

\paragraph{Brownian motion.} A $d$-dimensional Brownian motion $(W_t)_{t\ge0}$ is a continuous random process whose increments are Gaussian and independent of the past:
\begin{equation}
    W_t-W_s\sim\mathcal{N}(0,(t-s)I_d),
    \qquad 0\le s<t.
    \label{eq:background-brownian-increments}
\end{equation}
Its paths are continuous but extremely irregular. In one dimension, $W_t\sim\mathcal{N}(0,t)$, so the standard deviation at time $t$ is $\sqrt{t}$. Brownian motion should therefore be thought of as the continuous-time object whose increments have mean zero and covariance equal to elapsed time. This linear growth of variance is illustrated in Figure~\ref{back:fig:BM} and is exactly what allows Brownian noise to match the accumulated variance of many small stochastic-gradient steps.

\paragraph{What an SDE is.} The basic SDE used in this thesis has the form
\begin{equation}
    \diff X_t=b(X_t,t)\,\diff t+
    \sigma(X_t,t)\,\diff W_t,
    \qquad X_0=x_0.
    \label{eq:background-sde-basic}
\end{equation}
Here $X_t\in\R^d$ is the random state, $b$ is the \emph{drift}, $\sigma$ is the \emph{diffusion matrix}, and $W_t$ is Brownian motion.  Intuitively, the infinitesimal evolution of $X_t$ is shaped by two terms: i) The drift encodes the deterministic force; for SGD, this force is $-\nabla f$. ii) The Brownian term encodes the random evolution, and the diffusion matrix $\sigma$ modulates its covariance.  For SGD, this matrix will be proportional to the square root of the mini-batch covariance matrix $\Sigma$.

\begin{tcolorbox}[colback=gray!6,colframe=gray!25,coltitle=black,colbacktitle=gray!18,title={How to read an optimizer SDE}]
The drift says what deterministic force the optimizer creates on average.  The diffusion says how randomness enters the dynamics.  Most of the thesis consists of deriving these two objects for modern optimizers and then asking what they imply about loss evolution, stability, stationary variance, or hyperparameter transfer.
\end{tcolorbox}

\section{What SDEs Let Us Compute}
\label{sec:background-ito-tools}


SDEs are convenient because they come with their own version of calculus: It\^o calculus. This section gives the working dictionary used repeatedly in the main text; Appendix~\ref{app:ito} and Appendix~\ref{app:generators_laws} contain the formal statements.

\paragraph{It\^o's Lemma: the chain rule with a curvature correction.} Let $g:\R^d\to\R$ be twice differentiable and let
\begin{equation}
    \diff X_t=b(X_t)\,\diff t+
    \sigma(X_t)\,\diff W_t.
\end{equation}
Then It\^o's Lemma gives
\begin{equation}
\begin{aligned}
    \diff g(X_t)
    ={}&\left\langle \nabla g(X_t),b(X_t)\right\rangle\diff t
    +\frac{1}{2}\tr\!\left(
        \sigma(X_t)\sigma(X_t)^\top\nabla^2g(X_t)
    \right)\diff t \\
    &\quad +
    \left\langle \nabla g(X_t),\sigma(X_t)\,\diff W_t\right\rangle .
\end{aligned}
\label{eq:background-ito-lemma}
\end{equation}
Compared with the ordinary chain rule, there is an additional second-order term.  This term is not a minor technicality: it is the term through which noise and curvature interact.

\paragraph{The generator: expected infinitesimal change of observables.} Taking expectations in \eqref{eq:background-ito-lemma}, the martingale term vanishes under the usual integrability assumptions.  The expected infinitesimal evolution of $g(X_t)$ is governed by the generator
\begin{equation}
    \mathcal{L} g(x)
    =\left\langle \nabla g(x),b(x)\right\rangle
    +\frac{1}{2}\tr\!\left(
        \sigma(x)\sigma(x)^\top\nabla^2g(x)
    \right).
    \label{eq:background-generator}
\end{equation}
Many results in the thesis are obtained by applying this formula to a meaningful observable $g$: the loss, a Hamiltonian, a squared distance, or a local quadratic approximation.

\section{The SGD SDE and the \texorpdfstring{$\sqrt{\eta}$}{sqrt(eta)} Noise Scale}
\label{sec:background-sgd-sde-intuition}


This section derives the classical first-order SDE for mini-batch SGD at a heuristic level.  The derivation is presented first because it is the simplest way to understand why SDEs appear in stochastic optimization.  The formal weak approximation and moment-matching justification is deferred to Sections~\ref{sec:weak-approx} and~\ref{sec:moment-matching}.

\paragraph{The discrete update.} Mini-batch SGD with constant stepsize $\eta$ satisfies
\begin{equation}
    x_{k+1}-x_k=-\eta\nabla f_{\gamma_k}(x_k).
    \label{eq:sgd_update_background}
\end{equation}
Starting from $x$, write the one-step increment as
\begin{equation}
    \bar\Delta=-\eta\nabla f_\gamma(x)
    =-\eta\nabla f(x)-\eta\xi(x,\gamma),
    \label{eq:sgd_increment_background}
\end{equation}
where $\xi(x,\gamma)=\nabla f_\gamma(x)-\nabla f(x)$ is zero-mean with covariance $\Sigma(x)$.

\paragraph{One-step moments of SGD.} The first moment is
\begin{equation}
    \E\bar\Delta=-\eta\nabla f(x).
    \label{eq:sgd_first_moment_background}
\end{equation}
The second moment is
\begin{equation}
    \E[\bar\Delta\bar\Delta^\top]
    =\eta^2\left[
        \nabla f(x)\nabla f(x)^\top+\Sigma(x)
      \right].
    \label{eq:sgd_second_moment_background}
\end{equation}
Thus the random part of one SGD step has covariance $\eta^2\Sigma(x)$.

\paragraph{One-step moments of a candidate SDE.} Now consider a candidate small-noise SDE
\begin{equation}
    \diff X_t=b(X_t)\,\diff t+
    \sqrt{\eta}\,\sigma(X_t)\,\diff W_t.
    \label{eq:basic_sde_background}
\end{equation}
Over one optimizer time step $\Delta t=\eta$, its stochastic increment is roughly
\begin{equation}
    \sqrt{\eta}\,\sigma(x)(W_{t+\eta}-W_t)
    \stackrel{d}{=}
    \sqrt{\eta}\,\sigma(x)\sqrt{\eta}\,Z
    =\eta\sigma(x)Z,
    \qquad Z\sim\mathcal{N}(0,I_d).
\end{equation}
Its covariance is therefore $\eta^2\sigma(x)\sigma(x)^\top$.  Matching the first and second moments of the SDE increment with \eqref{eq:sgd_first_moment_background} and \eqref{eq:sgd_second_moment_background} gives
\begin{equation}
    b(x)=-\nabla f(x),
    \qquad
    \sigma(x)\sigma(x)^\top=\Sigma(x).
\end{equation}
Taking $\sigma(x)=\Sigma(x)^{1/2}$, the first-order SDE of mini-batch SGD is
\begin{equation}
    \boxed{
    \diff X_t=-\nabla f(X_t)\,\diff t
    +\sqrt{\eta}\,\Sigma(X_t)^{1/2}\,\diff W_t,
    \qquad X_0=x_0.
    }
    \label{eq:sgd_sde_background}
\end{equation}
The drift is the full-gradient flow; the diffusion covariance is the mini-batch gradient covariance.

\begin{tcolorbox}[colback=gray!6,colframe=gray!25,coltitle=black,colbacktitle=gray!18,title={A common source of confusion}]
As $\eta\to0$, the SDE noise vanishes and the limiting dynamics is the gradient-flow ODE.  The apparent asymmetry between drift and diffusion comes from the time rescaling $t=k\eta$: over one optimizer step, the drift is multiplied by $\Delta t=\eta$, while Brownian increments scale as $\sqrt{\Delta t}=\sqrt{\eta}$. Thus $\eta$ is not visible in the drift coefficient, but remains as the prefactor $\sqrt{\eta}$ in the diffusion so that the SDE produces $\bigO(\eta)$ stochastic fluctuations over one discrete step.
\end{tcolorbox}

\paragraph{The SGD loss calculation.} Apply It\^o's lemma to the objective value $f(X_t)$ in the SGD SDE \eqref{eq:sgd_sde_background}.  We obtain
\begin{equation}
\begin{aligned}
    \diff f(X_t)
    ={}&\left[-\|\nabla f(X_t)\|_2^2
    +\frac{\eta}{2}\tr\!\left(
      \Sigma(X_t)\nabla^2 f(X_t)
    \right)\right]\diff t \\
    &\quad +\sqrt{\eta}\,
    \left\langle\nabla f(X_t),\Sigma(X_t)^{1/2}\,\diff W_t\right\rangle .
\end{aligned}
\label{eq:sgd_loss_ito_background}
\end{equation}
Taking expectations removes the martingale term:
\begin{equation}
    \frac{\diff}{\diff t}\E f(X_t)
    =-\E\|\nabla f(X_t)\|_2^2
    +\frac{\eta}{2}\E\tr\!\left(
      \Sigma(X_t)\nabla^2 f(X_t)
    \right).
    \label{eq:expected_sgd_loss_background}
\end{equation}
This formula illustrates the value of the SDE representation. The first term is the deterministic descent contribution and is always non-positive. The second term is a noise--curvature correction: it is shaped by both the covariance of the stochastic gradient and the Hessian of the loss. In regions of positive curvature it acts as a cost of stochasticity and can increase the expected loss, while in directions of negative curvature it can instead help decrease the expected loss, as may happen near saddle points.

\begin{figure}%
    \centering
    \hspace{-1.8cm}
    \subfloat{{\includegraphics[width=0.55\linewidth]{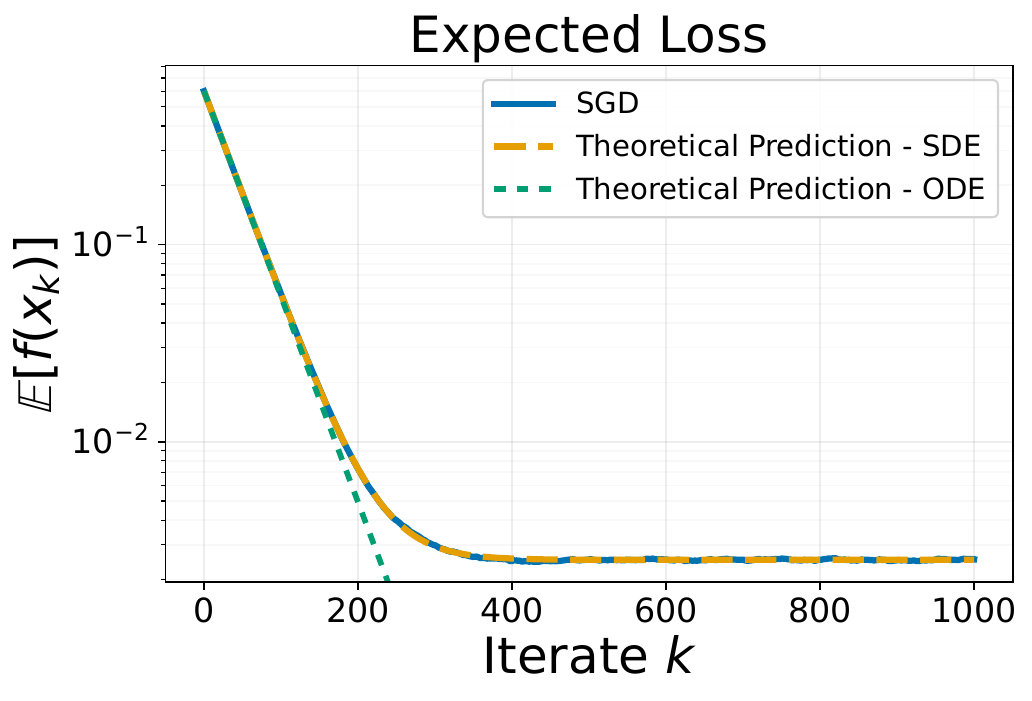} }}%
    \subfloat{{\includegraphics[width=0.55\linewidth]{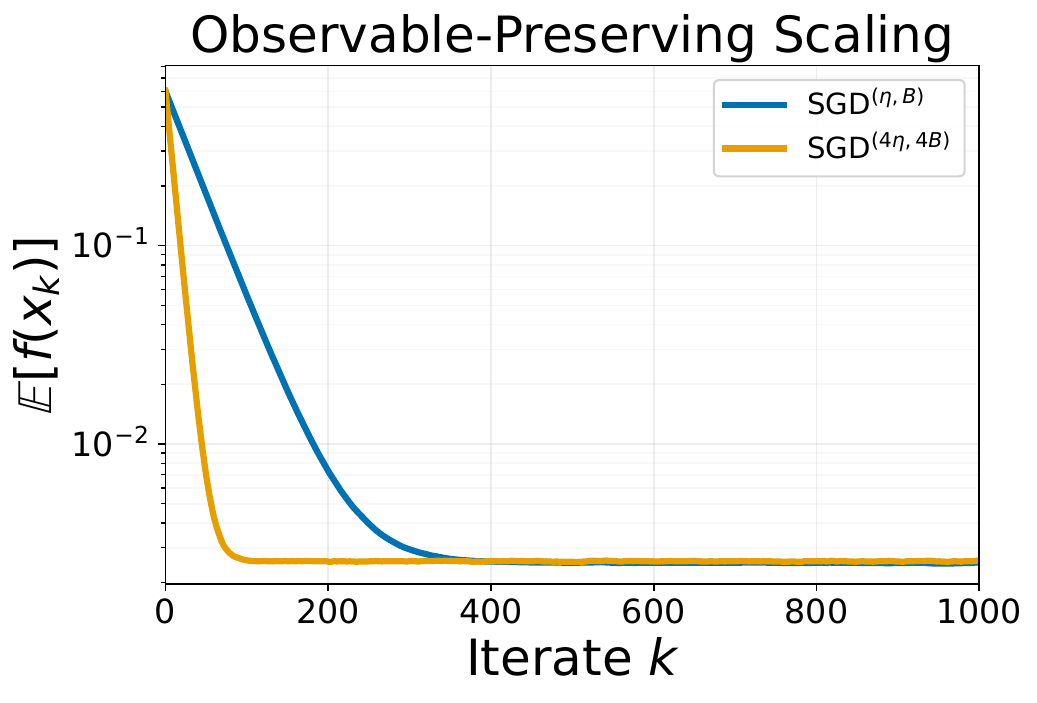} }} \\
\caption{
Illustrations of the finite-learning-rate effects captured by the SGD SDE viewpoint.
\textbf{Left:} The solid blue curve is a Monte Carlo estimate of $\E[f(x_k)]$, the dashed orange curve is the theoretical prediction corresponding to Eq.~\eqref{eq:strongly_convex_sgd_loss_bound_background}, and the dotted green curve is the deterministic gradient-flow prediction in the time scale $t=k\eta$. The SDE-based prediction accurately tracks SGD, while gradient flow does not capture the stochasticity of the discrete optimizer.
\textbf{Right:} Observable-preserving scaling law. The baseline method $\mathrm{SGD}^{(\eta,B)}$ is compared with the rescaled method $\mathrm{SGD}^{(4\eta,4B)}$. Importantly, the larger step size enables the rescaled method to reach its asymptotic regime faster. At the same time, scaling learning rate and batch size together approximately preserves the asymptotic expected loss, in line with Eq.~\eqref{eq:background_rescaled_sgd_loss_bound}: when $\kappa=\delta$, the convergence speed changes but the asymptotic term is preserved. This illustrates that the scaling law preserves a chosen observable rather than the full optimizer dynamics.
}
\label{back:fig:validation}
\end{figure}

\paragraph{A clean strongly convex bound.} Suppose now that $f$ is $\mu$-strongly convex and $L$-smooth. Here $L$-smooth means that the gradient is $L$-Lipschitz, while $\mu$-strong convexity means that $f(y)\ge f(x)+\langle \nabla f(x),y-x\rangle+\frac{\mu}{2}\|y-x\|_2^2$ for all $x,y$. For twice differentiable functions like the one we consider in this thesis, these assumptions imply $\mu I_d\preceq \nabla^2 f(x)\preceq L I_d$. Assume also that the mini-batch covariance is uniformly bounded as
\begin{equation}
    \lambda_{\max}(\Sigma(x))\le \sigma_g^2,
    \qquad x\in\R^d.
    \label{eq:bounded_covariance_background}
\end{equation}
Since $0\preceq \nabla^2 f(x)\preceq L I_d$, we have
\begin{equation}
    \tr\!\left(\Sigma(x)\nabla^2 f(x)\right)
    \le L\tr(\Sigma(x))
    \le Ld\sigma_g^2.
\end{equation}
Moreover, strong convexity implies the Polyak--Lojasiewicz inequality \citep{polyak1963gradient} $\|\nabla f(x)\|_2^2\ge 2\mu\bigl(f(x)-f^\star\bigr)$, where $f^\star=\min_x f(x)$.  To make the batch-size dependence explicit, suppose that the covariance of a single-sample gradient is uniformly bounded by $\lambda_{\max}(\Sigma_1(x))\le \sigma_g^2$.  Under independent mini-batch sampling, the covariance of the mini-batch estimator satisfies $\Sigma(x)=\Sigma_1(x)/B$, and hence $\tr(\Sigma(x)\nabla^2 f(x))\le Ld\sigma_g^2/B$.  Therefore \eqref{eq:expected_sgd_loss_background} gives
\begin{equation}
    \frac{\diff}{\diff t}\E\bigl[f(X_t)-f^\star\bigr]
    \le -2\mu\E\bigl[f(X_t)-f^\star\bigr]
    +\frac{\eta Ld\sigma_g^2}{2B}.
\end{equation}
Solving this scalar differential inequality yields
\begin{equation}
    \E\bigl[f(X_t)-f^\star\bigr]
    \le e^{-2\mu t}\bigl(f(x_0)-f^\star\bigr)
    +\frac{\eta Ld\sigma_g^2}{4\mu B}\bigl(1-e^{-2\mu t}\bigr).
    \label{eq:strongly_convex_sgd_loss_bound_background}
\end{equation}
Thus the SDE predicts exponential decay toward a noise floor, with an explicit dependence on the learning rate, batch size, curvature through $L$, strong-convexity constant $\mu$, dimension $d$, and gradient-noise scale $\sigma_g^2$. The left panel of Figure~\ref{back:fig:validation} illustrates this prediction on a quadratic example and compares it with the deterministic gradient-flow approximation.

\section{Observable-Preserving Scaling Laws}
\label{sec:background-scaling-laws}

The previous bound also illustrates how scaling laws are derived throughout the thesis. It may be tempting to choose hyperparameter scaling laws that preserve a formal SDE expression and then conclude that this somehow implies that the discrete optimizer has preserved its dynamics as well \citep{jastrzkebski2017three,Malladi2022AdamSDE}. However, the SDE is tied to a time parametrization and to an initial condition. Therefore, preserving the shape of an SDE does not, by itself, imply that the path properties of the discrete optimizer are preserved. A more detailed and quantitative discussion can be found in Appendix~\ref{adp:sec:BackgroundApp}. The key point is that a scaling law should specify \emph{which quantity is being preserved}. To make this point concrete, consider mini-batch SGD with learning rate $\eta$ and batch size $B$, which we now denote by $\mathrm{SGD}^{(\eta,B)}$:
\begin{equation}
    x_{k+1}=x_k-\eta\nabla f_{\gamma_k^B}(x_k).
\end{equation}
In this section only, let $\Sigma_1(x)$ denote the covariance of a single-sample gradient estimator, so that the covariance of the mini-batch gradient is $\Sigma_1(x)/B$ under independent sampling. The corresponding first-order SDE is
\begin{equation}
    \diff X_t=-\nabla f(X_t)\,\diff t
    +\sqrt{\frac{\eta}{B}}\,\Sigma_1(X_t)^{1/2}\,\diff W_t.
    \label{eq:background_sgd_sde_explicit_B}
\end{equation}

Let us now consider SGD with learning rate $\widetilde{\eta}$ and batch size $\widetilde{B}$ such that
\begin{equation}
    \widetilde{\eta}=\kappa\eta, \qquad \widetilde{B}=\delta B.
\end{equation}
There are two ways to write an SDE for the optimizer $\mathrm{SGD}^{(\widetilde{\eta},\widetilde{B})}$. If one uses the new time scale $\widetilde t=k\widetilde\eta$, then the SDE is
\begin{equation}
    \diff X_{\widetilde t}
    =
    -\nabla f(X_{\widetilde t})\,\diff \widetilde t
    +
    \sqrt{\frac{\widetilde\eta}{\widetilde B}}\,
    \Sigma_1(X_{\widetilde t})^{1/2}\,\diff W_{\widetilde t}
    =
    -\nabla f(X_{\widetilde t})\,\diff \widetilde t
    +
    \sqrt{\frac{\kappa\eta}{\delta B}}\,
    \Sigma_1(X_{\widetilde t})^{1/2}\,\diff W_{\widetilde t}.
    \label{eq:background_rescaled_sgd_new_time}
\end{equation}
It is important to notice that this is a valid model in its own time variable $\widetilde t$, and choosing $\kappa=\delta$ preserves the form of the SDE and recovers the well-known linear scaling law for SGD. However, the SDE in \eqref{eq:background_rescaled_sgd_new_time} and the original SDE \eqref{eq:background_sgd_sde_explicit_B} have the same form but use two different time variables, $t$ and $\widetilde t$. Moreover, this SDE hides the fact that the optimizer $\mathrm{SGD}^{(\widetilde{\eta},\widetilde{B})}$ moves $\kappa$ times faster than $\mathrm{SGD}^{(\eta, B)}$. Finally, if we recall that $\widetilde t = \kappa t$ and substitute this into \eqref{eq:background_rescaled_sgd_new_time}, we obtain
\begin{equation}
    \diff X_{\kappa t}
    =
    - \kappa \nabla f(X_{\kappa  t})\,\diff  t
    +
   \kappa \sqrt{\frac{ \eta}{ \delta B}}\,
    \Sigma_1(X_{\kappa  t})^{1/2}\,\diff W_{t}
    \label{eq:background_rescaled_sgd_new_time_2},
\end{equation}
which is expressed in the original time variable $t$ and does not preserve the dynamics of the original SDE unless $\kappa=1$. This reflects the fact that one cannot change the hyperparameters of SGD and expect to preserve its dynamics. As we will see below, it is instead possible to preserve specific statistics of the dynamics of SGD. To do this, we derive another SDE that keeps the original time scale $t=k\eta$ and treats $\kappa$ as a constant scheduler. The same discrete update is then modeled by
\begin{equation}
    \diff X_t
    =
    -\kappa\nabla f(X_t)\,\diff t
    +
    \kappa\sqrt{\frac{\eta}{\delta B}}\,
    \Sigma_1(X_t)^{1/2}\,\diff W_t.
    \label{eq:background_rescaled_sgd_original_time}
\end{equation}
This SDE now naturally encodes the fact that $\mathrm{SGD}^{(\widetilde{\eta},\widetilde{B})}$ moves $\kappa$ times faster than $\mathrm{SGD}^{(\eta, B)}$. Indeed, over one interval $\Delta t=\eta$, the drift contributes $-\kappa\eta\nabla f(x)$, and the Brownian term has covariance
\begin{equation}
    \kappa^2\frac{\eta}{\delta B}\,\Sigma_1(x)\cdot \eta = \frac{\kappa^2\eta^2}{\delta B}\,\Sigma_1(x),
\end{equation}
which matches the covariance of the stochastic part of one $\mathrm{SGD}^{(\kappa\eta,\delta B)}$ step. Consistent with what we discussed above for SGD, there is no combination of $\kappa$ and $\delta$ that preserves the dynamics of the SDE, unless $\kappa=\delta=1$.

Suppose, as above, that $f$ is $\mu$-strongly convex and $L$-smooth, and that $\lambda_{\max}(\Sigma_1(x))\le \sigma_g^2$. For the baseline SDE \eqref{eq:background_sgd_sde_explicit_B}, the asymptotic term in the expected-loss bound is
\begin{equation}
    A_{\eta,B}
    :=
    \frac{\eta Ld\sigma_g^2}{4\mu B}.
    \label{eq:background_sgd_asymptotic_term}
\end{equation}
For the rescaled SDE written in the original time scale \eqref{eq:background_rescaled_sgd_original_time}, the same calculation gives
\begin{equation}
    \E\bigl[f(X_t)-f^\star\bigr]
    \le
    e^{-2\mu\kappa t}\bigl(f(x_0)-f^\star\bigr)
    +
    \frac{\kappa}{\delta}A_{\eta,B}
    \bigl(1-e^{-2\mu\kappa t}\bigr).
    \label{eq:background_rescaled_sgd_loss_bound}
\end{equation}
Therefore, this bound shows that the optimizer $\mathrm{SGD}^{(\widetilde{\eta},\widetilde{B})}=\mathrm{SGD}^{(\kappa \eta,\kappa B)}$ now converges $\kappa$ times faster than $\mathrm{SGD}^{( \eta, B)}$ to an asymptotic loss floor $A_{\eta,B}$ multiplied by $\kappa/\delta$. If the goal is to preserve the asymptotic loss floor, one obtains the linear scaling law
\begin{equation}
    \kappa=\delta.
\end{equation}
In contrast to some treatments in the literature, this rule is not derived by claiming that the optimizer trajectory remains unchanged because an SDE form has been preserved. Indeed, preserving the dynamics of SGD (and of its SDE) is possible only if $\kappa=\delta=1$. This law is derived by preserving a specific statistic: the asymptotic term in the expected-loss bound.

This is the general strategy used in the thesis. First, we derive an SDE model in a time scale that keeps the relevant hyperparameter effects visible. Second, we choose an observable of interest, such as an asymptotic loss level. Third, we impose invariance of that observable under the desired hyperparameter transformation. The resulting scaling law is therefore tied to a precise quantity, not to an informal claim that the whole optimizer dynamics has been preserved.

\begin{tcolorbox}[colback=gray!6,colframe=gray!25,coltitle=black,colbacktitle=gray!18,title={Intuition: preserving an observable versus preserving the dynamics}]
Preserving the form of an SDE  has been mistakenly associated with the idea that this could imply that the optimizer dynamics is also preserved.  This is usually too strong: a rescaling can change the time scale, the augmented state, or the initial condition even when part of the equation looks the same.  The scaling laws in this thesis follow a weaker and more practical principle.  We first choose a statistic of interest---such as an asymptotic loss floor---and then rescale the hyperparameters so that this quantity is preserved. Thus, the laws preserve a specified observable, not the full stochastic path of the optimizer. The SDE is a tool for identifying which combination of hyperparameters controls a chosen statistic.  Different observables may lead to different scaling laws, and every such rule must ultimately be checked on the original discrete optimizer.
\end{tcolorbox}
This distinction becomes even more important for methods with augmented state.  For optimizers with momentum, adaptive buffers, clipping variables, or other auxiliary quantities, an SDE model is specified not only by its differential equation, but also by the state variables and their initial condition.  A hyperparameter transformation may leave part of the written differential equation unchanged while changing the auxiliary variables, the time scale, or the initial condition of the augmented process.  In that case, the SDE as a stochastic process has not been preserved; at most, part of its formal expression has been preserved.

This point is relevant when interpreting scaling laws obtained by keeping an SDE expression invariant, such as those proposed for adaptive methods in \citep{Malladi2022AdamSDE}.  If the augmented state and its initialization are not transformed consistently, such an argument should be understood as an informal guideline rather than as a proof that the full optimizer dynamics is unchanged.  This is why later chapters formulate scaling laws by preserving explicit SDE-level quantities: AdamW scaling laws preserve loss or stationary behavior, and distributed compression scaling laws preserve the relevant asymptotic performance or stability condition.

\begin{figure}[t]
    \centering
    \includegraphics[width=0.95\textwidth]{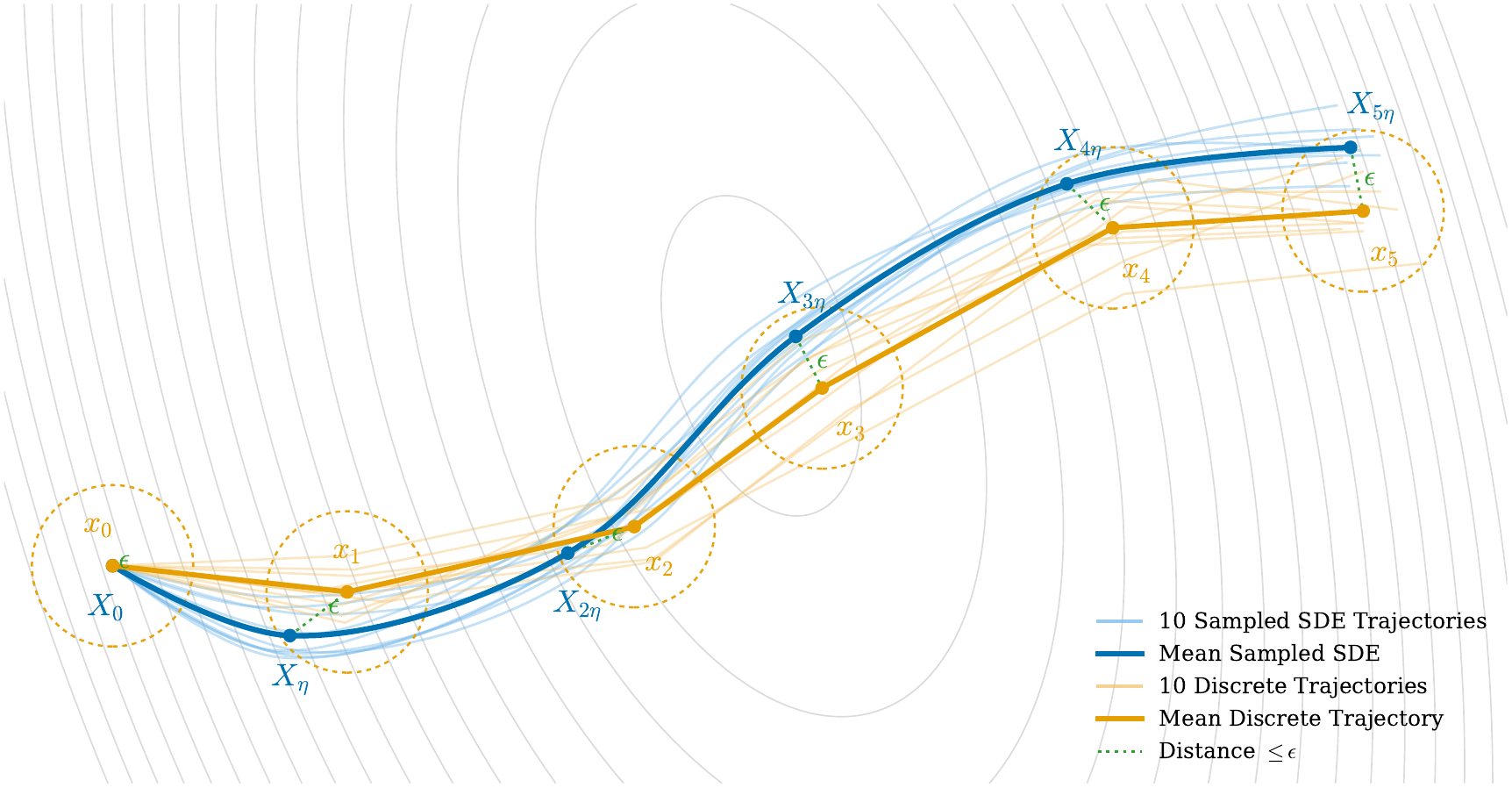}
    \caption{
Shadowing-style intuition for SDE--optimizer tracking. The light curves show realizations of a discrete stochastic optimizer and of its sampled SDE model, while the solid curves show the corresponding empirical means. The dashed balls and green connectors indicate closeness at matched sampling times. The figure is schematic: the formal framework used in this thesis compares laws and observables rather than individual paths.
}
    \label{fig:background_sde_discrete_shadowing}
\end{figure}

\section{Weak Approximation: What Is Being Approximated?}
\label{sec:weak-approx}


The SGD derivation above matched moments heuristically.  We now make precise the sense in which an SDE can approximate a discrete stochastic optimizer.  A discrete stochastic optimizer and an SDE usually live on different probability spaces.  The optimizer is driven by mini-batch indices, compression randomness, or privacy noise.  The SDE is driven by Brownian motion.  As anticipated in Section~\ref{sec:background-laws-and-sdes}, it is therefore not natural to demand that their individual sample paths coincide.  The weak approximation framework introduced by \citet{li2017stochastic,li2019stochastic} instead asks whether the two processes give nearly the same answers to a large class of statistical questions; the formal version used in the appendices is stated in Appendix~\ref{app:weak_approximation_framework}. Figure~\ref{fig:background_sde_discrete_shadowing} gives a visual intuition for this tracking viewpoint, inspired by the deterministic shadowing perspective of \citet{orvieto2019shadowing}.

\paragraph{Test functions as observables.} Let $\mathcal{G}$ be the class of continuous functions of at most polynomial growth:
\begin{equation}
    \mathcal{G}
    =\left\{g\in C(\R^d,\R):
      \exists k_1,k_2>0 \text{ such that }
      |g(x)|\le k_1(1+\|x\|_2^2)^{k_2}
      \right\}.
    \label{eq:polynomial_growth_background}
\end{equation}
For an integer $q\ge1$, let $\mathcal{G}^q$ denote the functions whose partial derivatives up to order $q$ also belong to $\mathcal{G}$.  These functions play the role of observables.  Choosing $g(x)=x_i$ compares means, choosing $g(x)=x_ix_j$ compares second moments, and choosing $g=f$ compares expected objective values, when $f$ belongs to the required class.

Throughout the thesis, a remainder such as $r_\eta(x)=O(\eta^p)$ means that there exists a function $G\in\mathcal{G}$, independent of $\eta$, such that $|r_\eta(x)|\le G(x)\eta^p$ for all $x$ in the region under consideration.  This convention is standard in the stochastic modified equation framework and keeps track of the polynomial-growth bounds needed to take expectations and sum local errors over many iterations; see Appendix~\ref{app:polynomial_growth_remainders}.

\begin{definition}[$\alpha$-order weak approximation]
\label{def:weak_approx_background}
Let $T>0$ and $K=\lfloor T/\eta\rfloor$.  A continuous-time process $(X_t)_{t\in[0,T]}$ is an \emph{$\alpha$-order weak approximation} of a discrete process $(x_k)_{k=0,\ldots,K}$ if, for every test function $g\in\mathcal{G}^{\alpha+1}$, there exists a constant $C$, independent of $\eta$, such that
\begin{equation}
    \max_{k=0,\ldots,K}
    \left|\E g(x_k)-\E g(X_{k\eta})\right|
    \le C\eta^\alpha.
    \label{eq:weak_approx_background}
\end{equation}
\end{definition}

This definition compares the law of the discrete iterate $x_k$ with the law of the SDE sampled at the matching time $k\eta$.  It is weak because it compares expectations of test functions, not individual trajectories.  It is finite-time because $T$ is fixed while $\eta>0$.

\paragraph{Weak versus strong approximation.} A strong approximation would require a coupling such that, for example,
\begin{equation}
    \E\|x_k-X_{k\eta}\|^2\le C\eta^{2\alpha}.
\end{equation}
This is a much more demanding statement: it forces the sample paths to be close realization by realization.  Weak approximation is better matched to the purpose of this thesis.  The SDE need not reproduce the exact random mini-batches of the optimizer. It only needs to reproduce the distributional effect of the update on the observables under study.

\begin{tcolorbox}[colback=gray!6,colframe=gray!25,coltitle=black,colbacktitle=gray!18,title={Intuition: pathwise versus weak}]
A pathwise approximation says: ``the same random experiment produces two close trajectories.''  A weak approximation says: ``the two random experiments produce similar statistics.''  The SDEs in this thesis are weak approximations: they are designed to capture the distributional effect of the optimizer, not to recreate the exact sequence of sampled mini-batches.
\end{tcolorbox}

\paragraph{Regularity assumptions.} The technical proofs require smoothness, growth, and moment assumptions.  For the objective-function part, the concrete sufficient condition used in the appendices is stated in Appendix~\ref{app:stoc_calculus}, Assumption~\ref{app:ass:regularity_f}.  The following representative condition summarizes the common principle behind our derivations.

\begin{assumption}[Schematic regularity condition]
\label{ass:regularity_background}
In the finite-sum setting used in this thesis, a convenient sufficient condition is that $f$ and the $f_i$ are sufficiently smooth, that their derivatives up to the required order have at most polynomial growth, and that the gradients are globally Lipschitz with at most affine growth. The SDE coefficients are assumed to satisfy the corresponding Lipschitz, growth, and smoothness conditions ensuring well-posedness.
\end{assumption}

\section{Moment Matching and Stochastic Modified Equations}
\label{sec:moment-matching}

Definition~\ref{def:weak_approx_background} is global in time and quantifies over many test functions, so it is not something one checks directly.  The central result of the stochastic modified equation framework is that a global weak approximation follows from a local one-step moment calculation; Appendix~\ref{app:local_to_global_weak_approx} states the corresponding local-to-global principle.

Fix a starting point $x\in\R^d$.  Let
\begin{equation}
    \bar\Delta(x):=x_1-x
\end{equation}
be the one-step increment of the discrete algorithm started at $x$.  Let
\begin{equation}
    \Delta(x):=X_\eta-x
    \label{eq:one_step_increments_background}
\end{equation}
be the increment of the candidate SDE over a time interval of length $\eta$, also started at $x$.

The proof compares the Taylor expansion of $\E~[g(x+\bar\Delta(x))]$ with that of $\E~[g(x+\Delta(x))]$.  If the moments of $\bar\Delta$ and $\Delta$ match to sufficiently high order, then the one-step expectations of every smooth test function match.  Repeating this comparison over $K\simeq T/\eta$ steps gives a finite-time weak approximation.  A local error of order $\bigO(\eta^{\alpha+1})$ accumulates over $\bigO(1/\eta)$ steps into a global error of order $\bigO(\eta^\alpha)$.

\paragraph{One-step moments of the optimizer SDE.} Consider again the small-noise SDE
\begin{equation}
    \diff X_t=b(X_t)\,\diff t+\sqrt{\eta}\,\sigma(X_t)\,\diff W_t,
    \qquad X_0=x.
    \label{eq:basic_sde_moment_background}
\end{equation}
Under Assumption~\ref{app:ass:regularity_f} and the corresponding smoothness and growth assumptions on $b$ and $\sigma$, its increment $\Delta=X_\eta-x$ satisfies the leading-order moment expansions recorded formally in Appendix~\ref{app:sde_one_step_expansions}:
\begin{align}
    \E[\Delta_i]
    &= \eta b_i(x)+O(\eta^2),
    \label{eq:sde_moment_1_background}
    \\
    \E[\Delta_i\Delta_j]
    &= \eta^2\left[
        b_i(x)b_j(x)+\bigl(\sigma(x)\sigma(x)^\top\bigr)_{ij}
    \right]+O(\eta^3),
    \label{eq:sde_moment_2_background}
    \\
    \E\!\left[\prod_{\ell=1}^s |\Delta_{i_\ell}|\right]
    &=O(\eta^s),\qquad s\ge3.
    \label{eq:sde_moment_high_background}
\end{align}
The first line identifies the drift, while the second identifies the diffusion covariance.

\paragraph{A first-order moment-matching theorem.} The following statement is a deliberately simplified version of the theorem used in the appendices: the more complete statement appears in Theorem~\ref{app:thm:milstein_moment_matching}.

\begin{theorem}[First-order moment matching]
\label{thm:moment_matching_background}
Let $T>0$ and $K=\lfloor T/\eta\rfloor$.  Suppose the discrete process and the candidate SDE satisfy the regularity and moment bounds of the weak approximation framework, in particular the objective regularity in Assumption~\ref{app:ass:regularity_f} when the finite-sum setting is used.  If, for every starting point $x$, the leading one-step moments of $\bar\Delta$ and $\Delta$ match in the sense
\begin{align}
    \left|\E\bar\Delta_i-\E\Delta_i\right|&\le K_1(x)\eta^2,
    \label{eq:first_moment_matching_background}\\
    \left|\E[\bar\Delta_i\bar\Delta_j]-\E[\Delta_i\Delta_j]\right|&\le K_2(x)\eta^2,
    \label{eq:second_moment_matching_background}
\end{align}
for functions $K_1,K_2\in\mathcal{G}$, and if the higher moments of both increments are controlled by polynomial-growth bounds of order at least $\eta^3$, then the SDE is a first-order weak approximation of the discrete process:
\begin{equation}
    \max_{k=0,\ldots,K}
    \left|\E g(x_k)-\E g(X_{k\eta})\right|
    \le C\eta,
    \qquad g\in\mathcal{G}^2.
    \label{eq:moment_matching_conclusion_background}
\end{equation}
\end{theorem}

\paragraph{First-order versus higher-order SMEs.} The first-order SDE usually has the form
\begin{equation}
    \diff X_t=b_0(X_t)\,\diff t+
    \sqrt{\eta}\,\sigma_0(X_t)\,\diff W_t.
    \label{eq:first_order_sme_background}
\end{equation}
A higher-order stochastic modified equation keeps more terms, for example
\begin{equation}
    \diff X_t=\bigl(b_0(X_t)+\eta b_1(X_t)\bigr)\,\diff t+
    \sqrt{\eta}\,\sigma_0(X_t)\,\diff W_t,
    \label{eq:higher_order_sme_background}
\end{equation}
and chooses $b_1$ so that a longer Taylor expansion of the SDE agrees with that of the discrete algorithm.

\paragraph{A useful recipe.} In the chapters that follow, the derivation usually takes the following form:
\begin{enumerate}[leftmargin=*]
    \item write the algorithm as a one-step increment $\bar\Delta$;
    \item compute $\E[\bar\Delta\mid x]$ and $\E[\bar\Delta\bar\Delta^\top\mid x]$ to the relevant order in $\eta$;
    \item compare with the SDE moment expansions \eqref{eq:sde_moment_1_background}--\eqref{eq:sde_moment_2_background};
    \item read off the drift $b$ and diffusion covariance $\sigma\sigma^\top$;
    \item use It\^o's lemma to derive convergence bounds, scaling laws, and more.
\end{enumerate}
This is the bridge from a discrete optimizer to the SDE-level statements used throughout the thesis.

\paragraph{Returning to SGD through the theorem.} For mini-batch SGD, the one-step moments in \eqref{eq:sgd_first_moment_background}--\eqref{eq:sgd_second_moment_background} match the SDE moment expansions \eqref{eq:sde_moment_1_background}--\eqref{eq:sde_moment_2_background} by taking
\begin{equation}
    b(x)=-\nabla f(x),
    \qquad
    \sigma(x)\sigma(x)^\top=\Sigma(x).
\end{equation}
Indeed, the first and second moments agree up to $\bigO(\eta^2)$ and the higher-order moments are $\bigO(\eta^3)$ under the corresponding moment bounds on the mini-batch noise.  Theorem~\ref{thm:moment_matching_background} therefore gives, under Assumption~\ref{ass:regularity_background} and the required moment bounds on the stochastic gradients,
\begin{equation}
    \max_{k=0,\ldots,\lfloor T/\eta\rfloor}
    \left|\E g(x_k)-\E g(X_{k\eta})\right|
    \le C\eta,
    \qquad g\in\mathcal{G}^2,
\end{equation}
where $X_t$ solves the SGD SDE \eqref{eq:sgd_sde_background}.  This is the formal version of the moment calculation used earlier in Section~\ref{sec:background-sgd-sde-intuition}.

\section{Limits of SDE Approximation}
\label{sec:limits_weak_approx_background}

SDE approximations are powerful, but they have a precise scope. The weak approximation framework is a popular way of making this scope rigorous: it is a finite-time, small-step, distributional statement about smooth observables. More generally, an SDE is a model of selected optimizer statistics, not a claim that the discrete optimizer is fully captured for every learning rate, architecture, sampling scheme, stability property, or downstream quantity. Appendix~\ref{app:weak_approx_scope_limitations} gives a more detailed map of these failure modes.  The main points needed for the rest of the thesis are the following.

\paragraph{It is not a pathwise approximation.} The Brownian path of the SDE is not meant to reproduce the exact mini-batch sequence of the optimizer.  Weak approximation compares distributions through expectations of test functions.  This is enough for many finite-time moment calculations, loss estimates, and scaling-law derivations, but it does not imply trajectory-by-trajectory closeness, basin transitions, or the realized oscillations of one training run.

\paragraph{It is a finite-time statement.} Definition~\ref{def:weak_approx_background} fixes a time horizon $T$ and then lets $\eta$ be small.  The constant in the error bound can depend on $T$, the dimension, and the regularity constants.  Thus, the theorem does not automatically justify conclusions about arbitrarily long training times. When the thesis studies the stationary loss, long-time covariance, or escape phenomena, those conclusions are therefore substantiated by empirical validation.

\paragraph{The observable class matters.} The guarantee is stated for smooth test functions of polynomial growth.  Means, second moments, and smooth losses often fit this template, but several quantities of practical interest do not.  Accuracy, zero-one loss, early stopping events, and many path-dependent notions of generalization are outside the classical test-function class.

\paragraph{The assumptions are sufficient conditions, not a description of all deep nets.} The approximation theorems require smoothness, polynomial growth, bounded moments, and conditions on the gradient noise and its covariance; see Assumption~\ref{app:ass:regularity_f} for the finite-sum version used in the appendices. These assumptions are convenient for Taylor expansions and for summing local errors, but modern neural-network training can violate them.  ReLU networks are nonsmooth, normalization layers can introduce singular behavior, and large-scale models are often better described by generalized or $(L_0,L_1)$-smoothness than by a single global Lipschitz constant \citep{zhang2019gradient,crawshaw2022robustness}.  The role of the SDE in this thesis is therefore not to remove these assumptions universally, but to state which regime is being modeled and to check the resulting predictions against the discrete algorithm in realistic scenarios.

\paragraph{Finite learning-rate effects can be the phenomenon of interest.} The formal small-$\eta$ statement becomes delicate when practitioners use learning rates large enough that finite-step effects are visible.  In such regimes, the gap between a discrete update and its continuous-time proxy is not merely a nuisance term; it can change equilibrium relations, scaling laws, or stability thresholds.  For example, \citet{Li2021validity} show regimes in which SDE validity supports linear scaling, but the converse fails: a scaling law can hold even when the SDE approximation itself is not valid.  Chapter~\ref{chap:l0l1} gives the thesis-level version of the same warning.

\paragraph{The noise model matters.} Brownian SDEs are natural when the accumulated effect of the stochastic update is captured by low-order moments.  This is not automatic.  Heavy-tailed fluctuations found in gradients have led to non-Gaussian alternatives, including L\'evy-driven models \citep{simsekli2019tailindex,gurbuzbalaban2021heavy,zhou2020towards}.

\paragraph{Higher-order approximations are not a cure-all.} Higher-order stochastic modified equations can improve the matching of finite-step bias for smooth observables, but they also introduce additional derivatives, stronger regularity requirements, and more complicated coefficients.  More importantly, a higher-order weak approximation is still tied to a specified observable class and time horizon.  It does not automatically better preserve qualitative properties such as stability thresholds, basin transitions, or long-time generalization behavior.  Chapter~\ref{chap:l0l1} gives a concrete example: the classical second-order model gives the wrong sign for the loss-expansion term that controls stability.  Thus, higher order is useful only when the added terms preserve the mechanism one wants to study.

\paragraph{The right SDE depends on the question.} There is no single continuous-time model that answers every question about a discrete optimizer.  A first-order SDE may be sufficient for a scaling law, a higher-order SME may be needed for finite-step bias, a local quadratic SDE may be appropriate near a minimizer, a non-Brownian model may be needed for heavy-tailed noise, and a stability-corrected SDE may be needed when the learning-rate threshold is the observable of interest. Therefore, it is important to pay attention to which phenomena the SDE is intended to model, and always validate the derived predictions on the original discrete method.

\part{How Curvature Interacts With Noise}
\label{part:geometry}
\begin{partintro}{Part I at a glance}

Part~\ref{part:geometry} studies how stochastic differential models separate the deterministic and stochastic mechanisms through which the local geometry of the loss landscape and batch noise interact and jointly shape the optimization dynamics.

Chapter~\ref{chap:sam} considers this question first for scalar losses. In the case of Sharpness-Aware Minimization, the SDEs show that curvature enters the dynamics in two distinct ways: through a drift correction, which acts as an implicit regularizer, and through a Hessian-dependent diffusion, which reshapes the stochastic fluctuations. Chapter~\ref{chap:minimax} then moves from scalar minimization to minimax dynamics, where the dynamics are governed by vector fields rather than by a single scalar potential. In this setting, the same drift--diffusion decomposition shows how extra-gradient and Hamiltonian-gradient corrections reshape rotational dynamics through curvature-noise interaction.

Together, these two chapters establish the geometric starting point of the thesis: the drift identifies the effective forces introduced by the algorithm, while the diffusion describes how the algorithm reshapes randomness according to curvature.

\end{partintro}


\chapter{SAM: Implicit Regularization, Curvature, and Flat Minima}
\label{chap:sam}

\vspace{-0.5em}

\noindent\hfill
\begin{minipage}{0.75\textwidth}
\small\itshape \setlength{\parskip}{0.45em}

\textnormal{\textbf{Me:}} ``I think I have it. I derived the SDE for SAM.''

\textnormal{\textbf{Antonio:}} ``Nice. And what did it teach you?''

\textnormal{\textbf{Me:}} ``Well... it is the SDE of SAM. I thought that was already the point.''

\textnormal{\textbf{Antonio:}} ``Not quite. The equation is only the receipt. Now we need to find out what we actually bought.''
\end{minipage}

\vspace{1.25em}


The first chapter of Part~\ref{part:geometry} asks whether the SDE viewpoint can make precise the geometric intuition behind \emph{Sharpness-Aware Minimization} (SAM). SAM differs from SGD by evaluating the gradient at a perturbed copy of the parameters, chosen so as to probe locally sharp directions of the loss. This simple modification is empirically associated with flatter minima and improved generalization, but the discrete update does not immediately reveal which part of the dynamics is responsible for this bias, nor whether the same mechanism can produce undesirable behavior elsewhere in the landscape.

This chapter answers these questions by deriving SDE models for SAM and for the two variants, in both the full-batch and mini-batch regimes. The models are shown to weakly approximate the corresponding discrete algorithms, but their main role is interpretive: they separate the deterministic force induced by the algorithm from the stochastic fluctuations generated by mini-batch sampling. This separation shows that SAM is not simply SGD on a harmlessly perturbed objective: the perturbation changes the drift through an implicit gradient-norm regularization term and changes the diffusion through curvature-dependent mini-batch noise.

The resulting drift--diffusion structure explains two sides of the same geometric mechanism. On the one hand, the drift correction penalizes large gradients, while the Hessian-dependent diffusion enlarges the stochastic fluctuations near high-curvature areas. Together, these effects provide a continuous-time mechanism for SAM's bias toward flatter minima. On the other hand, the same curvature-sensitive coefficients can also create less favorable behavior near critical points, including slow escape from, or attraction toward, saddle regions. The comparison with two of its variants further clarifies which effects come from normalization and which are intrinsic to the sharpness-aware perturbation.

Thus, the chapter turns the qualitative statement that ``SAM prefers flat minima'' into an explicit mechanism: the drift identifies the effective regularization introduced by the algorithm, while the diffusion shows how curvature modifies the geometry of the noise. This provides the first instance of the thesis's broader methodology and prepares the transition to Chapter~\ref{chap:minimax}, where the same geometric lens is applied not to a scalar loss landscape, but to stochastic vector fields with rotational, non-potential dynamics.

\begin{guidingbox}
\textbf{Question.} Which aspects of SAM's geometric bias and failure modes are visible through drift and diffusion?

\textbf{Answer.} The drift--diffusion decomposition shows that SAM's perturbation changes both the average motion and the stochastic fluctuations. In the drift, USAM, DNSAM, and SAM induce different gradient-norm regularizers; in the diffusion, mini-batch noise becomes curvature-dependent. These mechanisms make sharp regions dynamically unfavorable and also explain why SAM-like methods can slow down near, or be attracted toward, saddle-like regions.

\textbf{Reader payoff.} The chapter gives the first concrete example of the thesis methodology. By reading the drift as an implicit regularizer and the diffusion as curvature-shaped noise, the reader sees how an SDE can explain both the advertised flat-minima bias of SAM and the less favorable saddle behavior, a phenomenon previously observed empirically in the literature.

\end{guidingbox}

\paperbasedon{Monzio Compagnoni et al., \textit{An SDE for Modeling SAM: Theory and Insights} (ICML 2023)}{Appendix~\ref{app:sam}}
\section{Introduction} \label{sam:sec:intro}
\vspace{-2mm}

\begin{figure}%
    \centering
    \hspace{-1.8cm}
    \subfloat{{\includegraphics[width=0.55\linewidth]{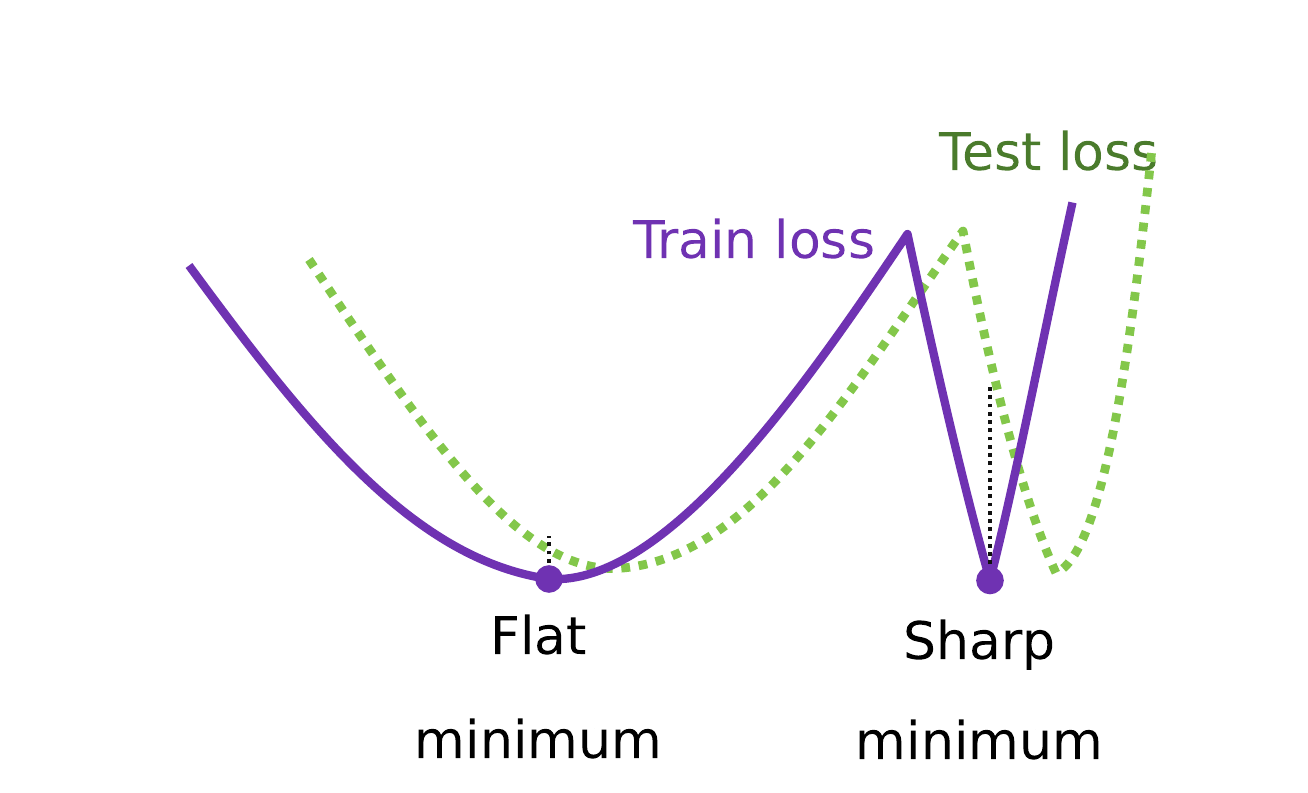} }}%
    \subfloat{{\includegraphics[width=0.49\linewidth]{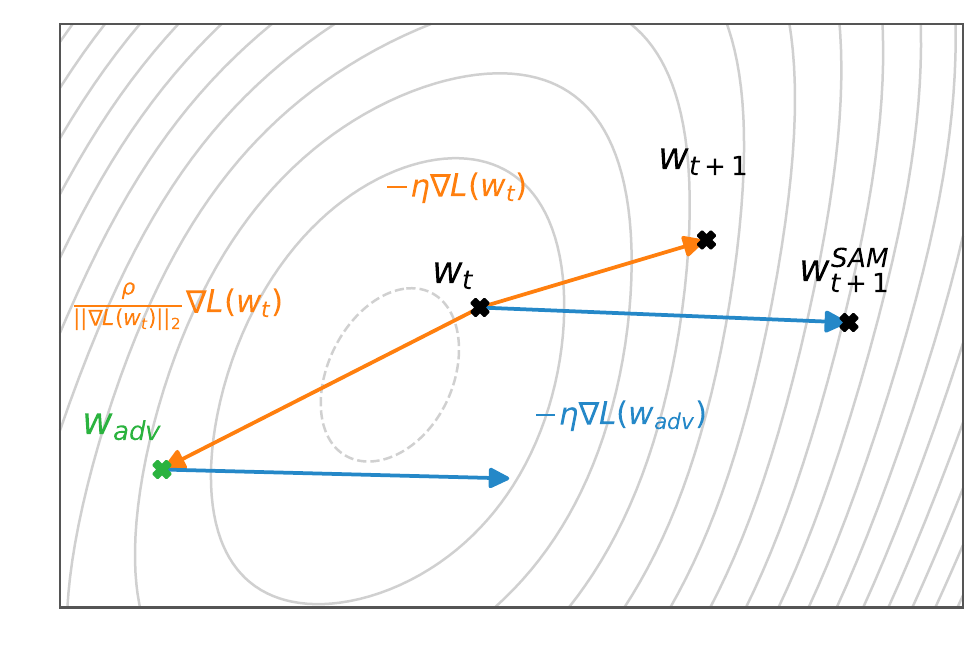} }} \\
\caption{
Flatness intuition and the SAM update.
\textbf{Left:} Flatness connects local robustness to generalization. A sharp minimum may achieve low training loss at a single point, but small perturbations in parameter space can produce a large increase in loss; when the test loss is shifted relative to the training loss, this sensitivity can translate into high test loss and poor generalization. A flat minimum, instead, remains low-loss in a neighborhood and is therefore more robust to this train--test mismatch.
\textbf{Right:} SAM operationalizes this preference for low-loss neighborhoods through a two-stage update. Starting from $w_t$, it first constructs a local adversarial point $w_{\mathrm{adv}}$ in the direction that increases the loss, and then evaluates the descent direction at $w_{\mathrm{adv}}$, producing $w_{t+1}^{\mathrm{SAM}}$ rather than the ordinary gradient step $w_{t+1}$.
}
\label{sam:fig:flatness}
\end{figure}

In modern overparameterized models, low training loss rarely identifies a unique solution. Many parameter vectors can fit the training data, but they may differ substantially in how the loss behaves under small perturbations of the weights. This observation is one reason why \emph{flatness} became a candidate explanation for generalization: a flat minimum is not only a point with low empirical loss, but a region in which the empirical loss remains low in a neighborhood of the parameters~\citep{hochreiter1997flat}. This local-robustness viewpoint is also compatible with PAC-Bayesian perspectives, where generalization is controlled by the loss of a distribution over nearby parameters rather than only by the loss at a single point~\citep{Dziugaite2017PacBayes,jiang2019fantastic}. Empirically, large-batch training has been associated with sharper solutions and worse generalization~\citep{keskar2016large}. The goal is not to claim that every scalar sharpness measure is universally predictive, but rather to explain why an optimizer that prefers low-loss neighborhoods, rather than isolated low-loss points, can have a meaningful generalization bias. The left panel of Figure~\ref{sam:fig:flatness} illustrates this local-robustness view: a sharp minimum may achieve low training loss at a single point, but a small displacement in parameter space can correspond to a much larger test loss, whereas a flat minimum remains low-loss in a neighborhood.

Sharpness-Aware Minimization (SAM), introduced by \citet{foret2020sharpness}, turns this flatness intuition into an optimization rule. Ignoring the optional explicit $\ell_2$ regularization term for notational simplicity, the idealized SAM objective is
\begin{equation}\label{sam:eq:SAM_robust_objective}
    f_{\rho}(x) := \max_{\lVert \epsilon \rVert_2 \leq \rho} f(x+\epsilon),
\end{equation}
where $\rho>0$ is the neighborhood radius. The inner maximization searches for a local adversarial perturbation of the parameters. Minimizing $f_{\rho}$ therefore asks not only that $f(x)$ be small, but that the loss remain small in a ball around $x$. This is the precise sense in which SAM operationalizes the preference for flat minima.

Computing the exact maximizer in~\eqref{sam:eq:SAM_robust_objective} is generally infeasible. SAM therefore replaces the inner problem by its first-order Taylor approximation around $\epsilon=0$:
\begin{equation}\label{sam:eq:SAM_taylor_inner}
    f(x+\epsilon) \approx f(x) + \epsilon^{\top}\nabla f(x).
\end{equation}
For the Euclidean ball, the maximizer of the linearized problem is obtained by moving in the gradient direction,
\begin{equation}\label{sam:eq:SAM_eps_full}
    \hat \epsilon(x) = \rho \frac{\nabla f(x)}{\lVert \nabla f(x) \rVert_2},
\end{equation}
whenever $\nabla f(x)\neq 0$. Differentiating the approximate robust objective still involves the derivative of $\hat \epsilon(x)$, which introduces Hessian-vector terms. The practical SAM update drops this second-order contribution and uses the approximation
\begin{equation}\label{sam:eq:SAM_grad_approx}
    \nabla f_{\rho}(x) \approx \nabla f(x+\hat \epsilon(x)).
\end{equation}
In the mini-batch setting, recalling that $\gamma_k$ denotes the mini-batch sampled at iteration $k$ and that $\nabla_x f_{\gamma_k}$ is the corresponding mini-batch gradient, the perturbation is computed from the same stochastic gradient used to evaluate the outer gradient. This gives the SAM iteration studied in this chapter:
\begin{equation}\label{sam:eq:SAM_Discr_Update}
    x_{k+1}=x_k-\eta \nabla f_{\gamma_k}\left(x_k + \rho \frac{\nabla f_{\gamma_k}(x_k)}{\lVert \nabla f_{\gamma_k}(x_k) \rVert_2}\right).
\end{equation}
The right panel of Figure~\ref{sam:fig:flatness} visualizes this two-stage construction: SAM first forms the perturbed point and then evaluates the descent direction there, rather than at the original iterate.

\paragraph{Two comparison algorithms.}
SAM is difficult to analyze directly because the perturbation direction contains a normalization with respect to the norm of the stochastic gradient. We therefore compare it with two variants that isolate different parts of the mechanism. The first is USAM, introduced by \citet{andriushchenko2022towards}, which removes the normalization in the perturbation direction:
\begin{equation} \label{sam:eq:USAM_Discr_Update}
    x_{k+1}=x_k-\eta \nabla f_{\gamma_k}\left(x_k + \rho \nabla f_{\gamma_k}(x_k) \right).
\end{equation}
USAM is useful because it is analytically simpler, but it is not always a faithful proxy for SAM. To make the role of the normalization more visible, we also introduce DNSAM, where the stochastic direction is normalized by the full-gradient norm:
\begin{equation}\label{sam:eq:DNSAM_Discr_Update}
    x_{k+1}=x_k-\eta \nabla f_{\gamma_k}\left(x_k + \rho \frac{\nabla f_{\gamma_k}(x_k)}{\lVert \nabla f(x_k) \rVert_2}\right).
\end{equation}
DNSAM is not proposed as a practical optimizer, since computing $\lVert \nabla f(x_k)\rVert_2$ requires access to the full gradient. Its role is diagnostic: it sits between USAM and SAM and lets us separate effects caused by the sharpness-aware perturbation from effects caused by the random normalization.

\paragraph{What this chapter does.}
The chapter follows the derive-read-test pattern established in Chapter~\ref{chap:background}. First, we derive SDEs for USAM, DNSAM, and SAM. We distinguish two perturbation scalings. The first, $\rho=\mathcal{O}(\eta)$, should be read as an analytic small-radius baseline rather than as the regime in which SAM is typically used in practice: the perturbation is of the same order as the learning-rate step and is therefore too small to change the first-order SDE. In this regime, USAM, DNSAM, and SAM behave like SGD at the level of weak approximation considered here. The second, $\rho=\mathcal{O}(\sqrt{\eta})$, is the practically relevant scaling and it captures the case in which the SAM perturbation is large enough relative to the learning-rate step to survive in the continuous-time model. In this moderate-radius regime, the perturbation produces new drift and diffusion terms.

The drift terms show that the three methods implicitly optimize different gradient-norm regularized losses: USAM contributes a squared gradient-norm penalty, DNSAM contributes a gradient-norm penalty, and SAM contributes an expected stochastic gradient-norm penalty. The diffusion terms show that the mini-batch noise becomes curvature-dependent through Hessian terms. This explains the flat-minima bias from the drift-diffusion viewpoint: sharp regions are not only affected by the modified average motion, but also become noisier and therefore less dynamically stable.

The same mechanism has a second side. Since the regularization terms favor small gradients, increasing $\rho$ can also make critical points attractive regardless of whether they are minima, saddles, or maxima. We therefore study quadratic models near critical points and show that USAM, DNSAM, and SAM can exhibit saddle-related failure modes. The experiments then check both aspects of the analysis: the validity of the SDEs and the predicted behavior near saddles.

\section{Background on SAM}\label{sam:sec:RelWorks}

\paragraph{Sharpness, SAM, and its variants.}
SAM is motivated by the connection between flatness or sharpness of the loss landscape and generalization, a theme going back at least to \citet{hochreiter1997flat} and later empirical and PAC-Bayesian studies such as \citet{keskar2016large,Dziugaite2017PacBayes,jiang2019fantastic}. The optimizer of \citet{foret2020sharpness} turns this motivation into the local robust objective in~\eqref{sam:eq:SAM_robust_objective}. Several variants were subsequently proposed, including ASAM \citep{kwon2021asam}, ESAM \citep{du2021efficient}, GSAM \citep{zhuang2022surrogate}, and randomized or variational variants \citep{ujvary2022rethinking}. This chapter does not attempt to compare that entire family. Instead, it focuses on the original SAM update and on two analytically useful proxies, USAM and DNSAM.

\paragraph{Dynamics of SAM.}
The deterministic and stochastic dynamics of SAM are still not fully understood. For convex quadratics, \citet{bartlett2022dynamics} show that SAM can converge to a cycle oscillating in the direction of largest curvature, and they also describe a drift toward wider minima beyond the quadratic case. The analysis of \citet{wen2022does} further clarifies which notion of sharpness is regularized and distinguishes the full-batch and mini-batch behaviors: in their analysis, full-batch SAM is tied to the largest Hessian eigenvalue, whereas mini-batch SAM is connected to the trace of the Hessian. The USAM variant of \citet{andriushchenko2022towards} removes the normalization and is easier to analyze, but the comparison developed below shows that this simplification changes the implicit regularization and the saddle behavior in important ways.

\paragraph{Saddles and continuous-time SAM models.}
Saddle behavior is especially relevant here because SAM's perturbation is designed to favor flatness, not specifically minima. \citet{rangwani2022escaping} argue that USAM can escape saddles faster than SGD in some cases, but their argument relies on tools developed for SGD. Around the same time as the work underlying this chapter, \citet{kim2023stability} informally derived an SDE for USAM near critical points using a quadratic approximation. The SDEs derived here differ in two ways that matter for the thesis narrative: they are obtained as weak approximations of the actual algorithms, and they are not restricted to a local quadratic model, although quadratic models are later used to extract explicit saddle insights.

\section{Formal Statements \& Insights: The SDEs}\label{sam:sec:Insights}
\vspace{-2mm}

\begin{figure}%
    \centering
    \subfloat{{\includegraphics[width=0.49\linewidth]{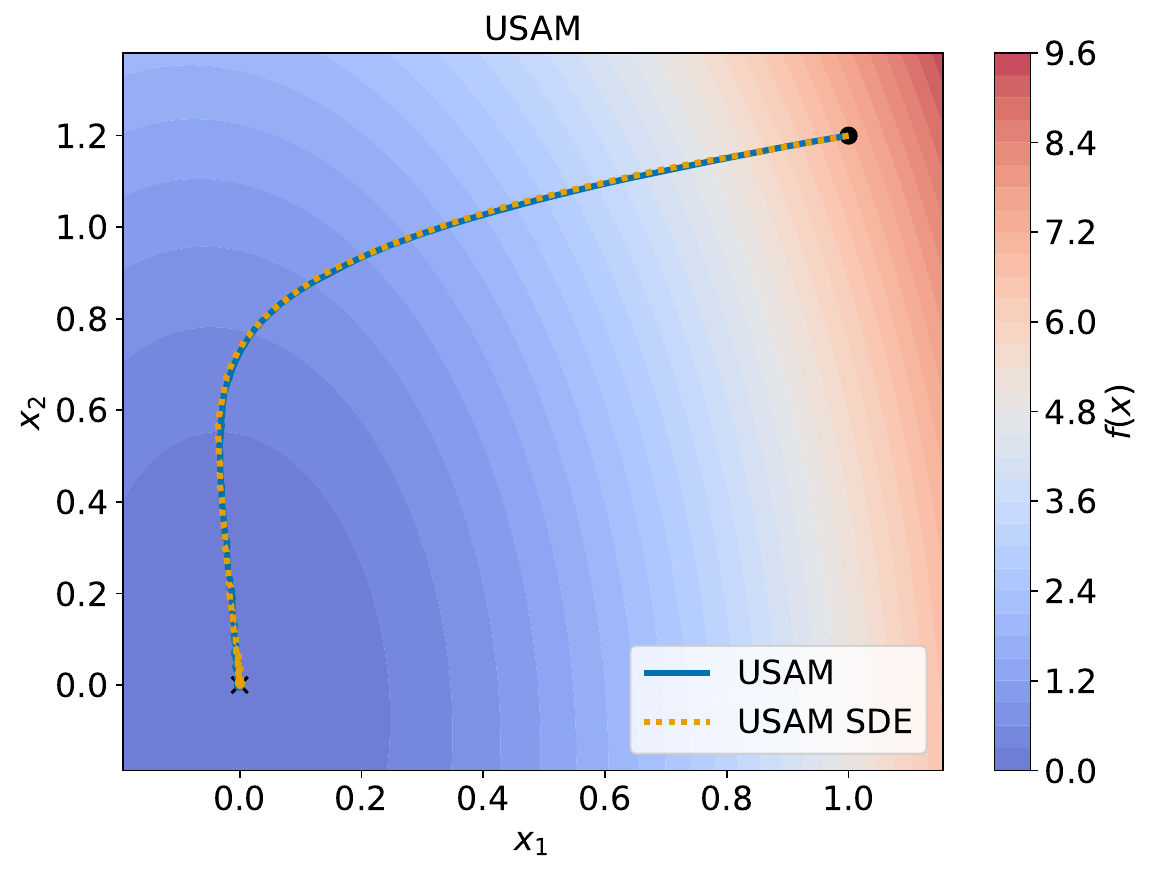} }}%
    \subfloat{{\includegraphics[width=0.49\linewidth]{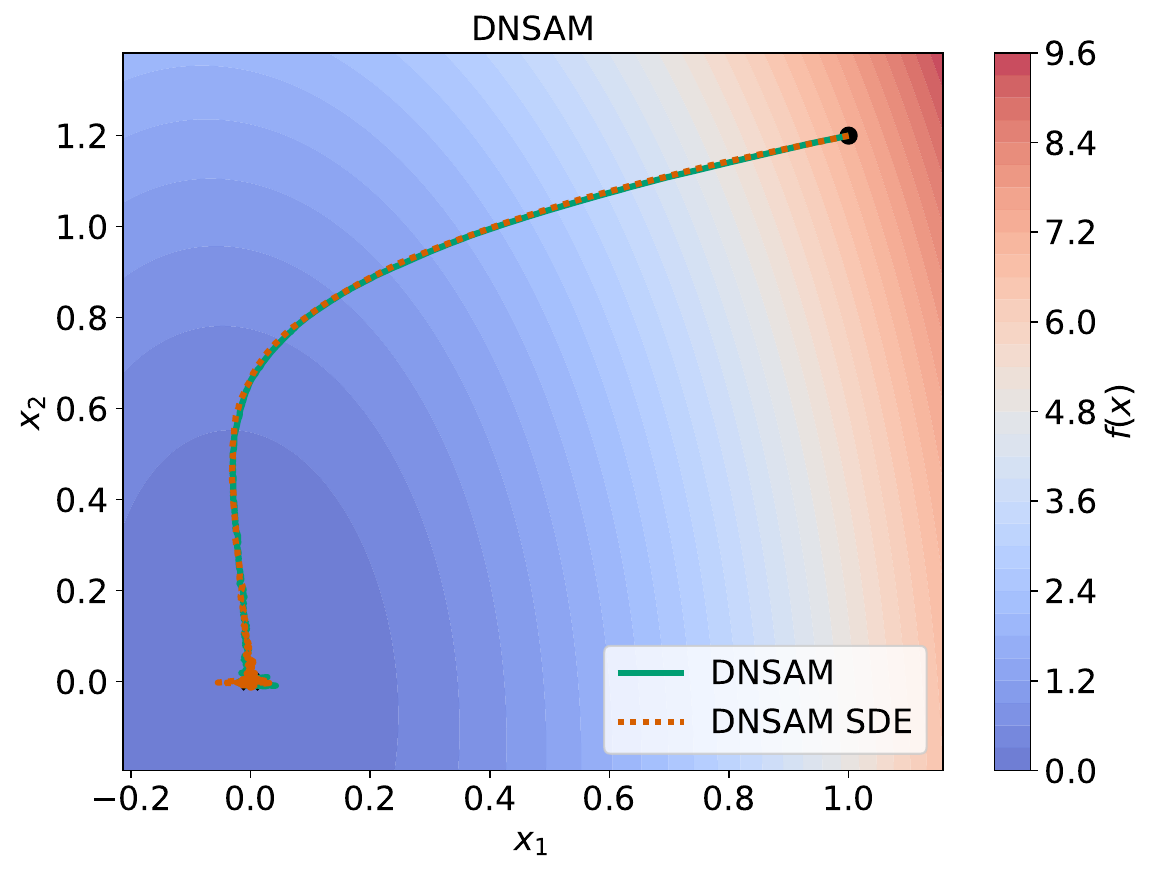} }} \\
    \subfloat{{\includegraphics[width=0.49\linewidth]{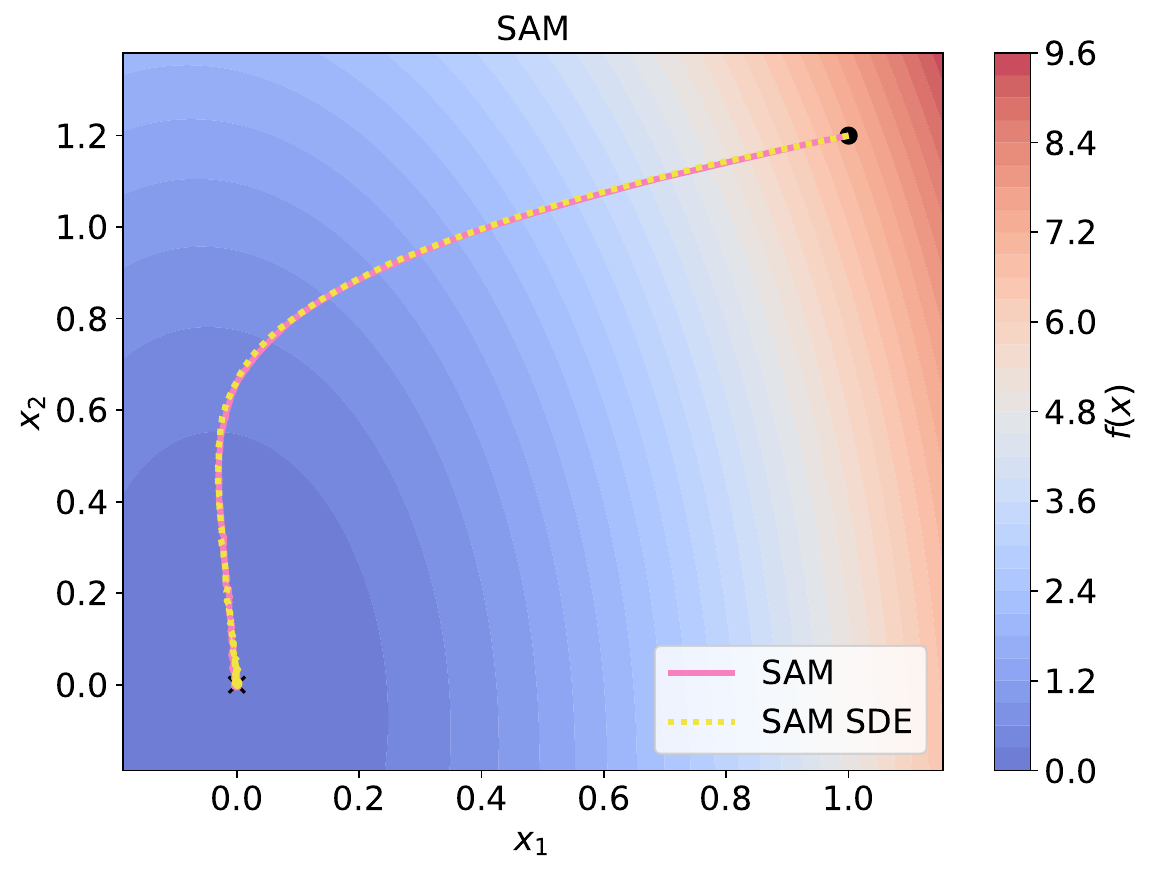} }}%
    \subfloat{{\includegraphics[width=0.49\linewidth]{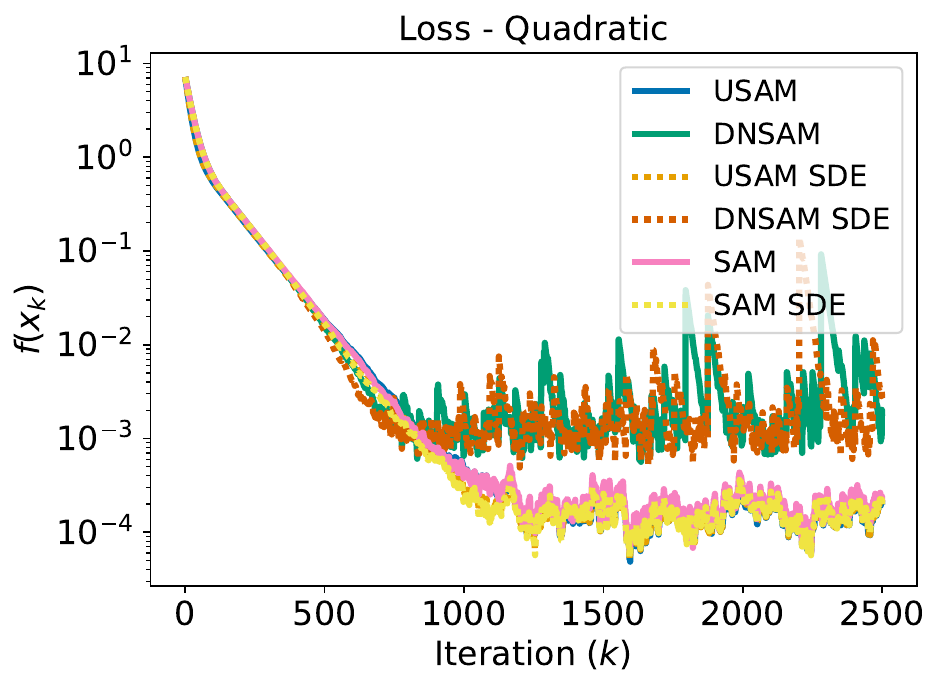} }}%
\caption{
Visual validation of the SDE approximations for SAM and its variants.
\textbf{Top-left:} USAM and its SDE approximation follow nearly identical trajectories on the loss landscape.
\textbf{Top-right:} DNSAM and its SDE approximation exhibit the same qualitative motion, including the stronger stochastic fluctuations near the low-loss region.
\textbf{Bottom-left:} SAM and its SDE approximation closely track each other along the optimization path.
\textbf{Bottom-right:} The loss trajectories, averaged over $10$ runs, show that the SDEs reproduce the behavior of the corresponding discrete algorithms not only in parameter space, but also at the level of the objective value.
Together, the panels illustrate that the drift and curvature-dependent diffusion terms derived in this section are not merely formal corrections: they are needed to capture the observed dynamics of USAM, DNSAM, and SAM.
}
    \label{sam:fig:SDE_Valid}%
\end{figure}

We now present the SDEs of USAM, DNSAM, and SAM. All statements in this section use the weak-approximation framework introduced in Chapter~\ref{chap:background}, while the assumptions and proofs are deferred to Appendix~\ref{app:sam}.

Since SGD is the reference point for the chapter, we report here its order-1 weak approximation~\citep{li2017stochastic,li2019stochastic},
\begin{equation} \label{sam:eq:SGD_Equation_Insights_main}
dX_t = -\nabla f(X_t) d t + \sqrt{\eta}\left( \Sigma^{\mathrm{SGD}}(X_t)\right)^{\frac{1}{2}}dW_t ,
\end{equation}
where
\begin{equation}\label{sam:eq:SGD_Covariance_Insights_main}
\Sigma^{\mathrm{SGD}}(x)
=
\mathbb{E}\left[
\left(\nabla f(x)-\nabla f_{\gamma}(x)\right)
\left(\nabla f(x)-\nabla f_{\gamma}(x)\right)^\top
\right]
\end{equation}
is the covariance of the mini-batch gradient noise. This baseline separates the two quantities against which the SAM-type SDEs will be compared: the drift is the gradient-flow force $-\nabla f$, while the diffusion is determined by the SGD covariance. The question is therefore whether the SAM perturbation leaves these two objects unchanged, or whether it produces new drift and diffusion terms.

It is useful to first record the small-radius regime as a sanity check. Theorems~\ref{sam:thm:USAM_SGD},~\ref{sam:thm:DNSAM_SGD}, and~\ref{sam:thm:SAM_SGD} show that when $\rho=\mathcal{O}(\eta)$, the perturbation is too small to affect the first-order continuous-time model. In this case, the SGD SDE in Eq.~\ref{sam:eq:SGD_Equation_Insights_main} remains an order-1 weak approximation for USAM, DNSAM, and SAM. This confirms that the small-radius scaling does make SAM distinct from SGD in a meaningful way.

The more informative and practically relevant regime is $\rho=\mathcal{O}(\sqrt{\eta})$. At this scale, the perturbation contributes at the same order as the stochastic fluctuations. The drift then exposes the implicit regularization induced by the perturbation, while the diffusion shows how curvature reshapes the mini-batch noise. We present the resulting SDEs in steps that move progressively closer to SAM: first USAM, then DNSAM, and finally SAM itself.

\subsection{USAM SDE}

\begin{theorem}[USAM SDE - Informal Statement of Theorem~\ref{sam:thm:USAM_SDE}] \label{sam:thm:USAM_SDE_Insights}
Under sufficient regularity conditions and $\rho=\mathcal{O}(\sqrt{\eta})$, the solution of the following SDE is an order-1 weak approximation of the discrete update of USAM \eqref{sam:eq:USAM_Discr_Update}:
\begin{align}\label{sam:eq:USAM_SDE_Insights}
dX_t & = -\nabla \Tilde{f}^{\text{USAM}}(X_t) d t +  \sqrt{\eta\left( \Sigma^{\text{SGD}}(X_t)+ \rho \left( \tilde{\Sigma}(X_t) + \tilde{\Sigma}(X_t) ^{\top} \right) \right)}dW_t,
\end{align}
where $\tilde{\Sigma}(x)$ is defined as
\begin{align} \label{sam:eq:USAM_sigma_star_Insights}
 & \mathbb{E} \left[ \left( \nabla f\left(x\right) - \nabla f_{\gamma}\left(x\right) \right) \cdot  \left(\mathbb{E} \left[ \nabla^2 f_{\gamma}(x) \nabla f_{\gamma}(x)\right] - \nabla^2 f_{\gamma}(x) \nabla f_{\gamma}(x) \right)^{\top} \right] 
\end{align}
and $\Tilde{f}^{\text{USAM}}(x):= f(x) + \frac{\rho}{2} \mathbb{E} \left[ \lVert \nabla f_{\gamma}(x) \rVert^2_2\right].$
\end{theorem}

To have a more direct comparison with the SDE of SGD (Eq.~\ref{sam:eq:SGD_Equation_Insights_main}), we prove Corollary~\ref{sam:thm:USAM_SDE_Simplified_Insights}, a consequence of Theorem~\ref{sam:thm:USAM_SDE_Insights} that provides a more interpretable SDE for USAM.
\vspace{2mm}

\begin{corollary}[Informal Statement of Corollary~\ref{sam:thm:USAM_SDE_Simplified}] \label{sam:thm:USAM_SDE_Simplified_Insights}
Under the assumptions of Theorem~\ref{sam:thm:USAM_SDE_Insights} and assuming a constant gradient noise covariance, i.e.~$\nabla f_{\gamma}(x) = \nabla f(x) + Z$ such that $Z$ is a noise vector that does not depend on $x$, the solution of the following SDE is the order-1 weak approximation of the discrete update of USAM \eqref{sam:eq:USAM_Discr_Update}:
\begin{align}\label{sam:eq:USAM_SDE_Simplified_Insights}
dX_t = & -\nabla \Tilde{f}^{\text{USAM}}(X_t) d t + \left(I_d+ \rho \nabla^2 f(X_t) \right)\left(\eta \Sigma^{\text{SGD}}\left(X_t\right)\right)^{1 / 2} dW_t,
\end{align}
where $\Tilde{f}^{\text{USAM}}(x):= f(x) + \frac{\rho}{2} \lVert \nabla f(x) \rVert^2_2.$
\end{corollary}

Corollary~\ref{sam:thm:USAM_SDE_Simplified_Insights} shows that the dynamics of USAM is equivalent to that of SGD on a regularized loss and with an additional noise component that depends on the curvature of the landscape (captured by the term $\nabla^2 f$).

\subsection{DNSAM: A step towards SAM}
 
\begin{theorem}[DNSAM SDE - Informal Statement of Theorem~\ref{sam:thm:DNSAM_SDE}] \label{sam:thm:DNSAM_SDE_Insights}
Under sufficient regularity conditions, assuming a constant gradient noise covariance, i.e.~$\nabla f_{\gamma}(x) = \nabla f(x) + Z$ such that $Z$ is a noise vector that does not depend on $x$, and $\rho = \mathcal{O}(\sqrt{\eta})$, the solution of the following SDE is the order-1 weak approximation of the discrete update of DNSAM \eqref{sam:eq:DNSAM_Discr_Update}:
\begin{align}\label{sam:eq:DNSAM_SDE_Insights}
dX_t = & -\nabla \Tilde{f}^{\text{DNSAM}}(X_t) d t +  \left( I_d + \rho \frac{\nabla^2 f(X_t)}{\lVert \nabla f(X_t) \rVert_2} \right) \left(\eta \Sigma^{\text{SGD}}(X_t)\right)^{\frac{1}{2}} dW_t
\end{align}
and $\Tilde{f}^{\text{DNSAM}}(x) = f(x) + \rho \lVert \nabla f(x) \rVert_2$.
\end{theorem}

Theorem~\ref{sam:thm:DNSAM_SDE_Insights} shows that, similarly to USAM, the dynamics of DNSAM is equivalent to that of SGD on a regularized loss with an additional noise component that depends on the curvature of the landscape. The key difference from USAM is the factor $\lVert \nabla f(X_t)\rVert_2^{-1}$ in the diffusion: as the dynamics approaches a critical point, the DNSAM volatility can become large.

\subsection{SAM SDE}

\begin{theorem}[SAM SDE - Informal Statement of Theorem~\ref{sam:thm:SAM_SDE}] \label{sam:thm:SAM_SDE_Insights}
Under sufficient regularity conditions and $\rho = \mathcal{O}(\sqrt{\eta})$, the solution of the following SDE is the order-1 weak approximation of the discrete update of SAM \eqref{sam:eq:SAM_Discr_Update}:
\begin{align}\label{sam:eq:SAM_SDE_Insights}
dX_t = & -\nabla \Tilde{f}^{\text{SAM}}(X_t) d t+ \sqrt{\eta\left( \Sigma^{\text{SGD}}(X_t)+ \rho \left( \Hat{\Sigma}(X_t) + \Hat{\Sigma}(X_t) ^{\top} \right) \right)}dW_t 
\end{align}
where $\Hat{\Sigma}(x)$ is defined as
\begin{align} \label{sam:eq:SAM_sigma_star_Insights}
& \mathbb{E} \left[ \left( \nabla f\left(x\right) - \nabla f_{\gamma}\left(x\right) \right) \cdot \left( \E \left[\frac{\nabla^2 f_{\gamma}(x)\nabla f_{\gamma}(x) }{\lVert \nabla f_{\gamma}(x) \rVert_2} \right]- \frac{\nabla^2 f_{\gamma}(x)\nabla f_{\gamma}(x) }{\lVert \nabla f_{\gamma}(x) \rVert_2} \right)^{\top} \right]
\end{align}
and $\Tilde{f}^{\text{SAM}}(x):= f(x) + \rho \mathbb{E} \left[ \lVert \nabla f_{\gamma}(x) \rVert_2\right].$
\end{theorem}

To have a more direct comparison with the SDE of SGD (Eq.~\ref{sam:eq:SGD_Equation_Insights_main}), we derive a corollary of Theorem~\ref{sam:thm:SAM_SDE_Insights} that provides a more insightful SDE for SAM.

\begin{corollary}[Informal Statement of Corollary~\ref{sam:thm:SAM_SDE_Simplified}] \label{sam:thm:SAM_SDE_Simplified_Insights}
Under the assumptions of Theorem~\ref{sam:thm:SAM_SDE_Insights} and assuming a constant gradient noise covariance, i.e.~$\nabla f_{\gamma}(x) = \nabla f(x) + Z$ such that $Z$ is a noise vector that does not depend on $x$, the solution of the following SDE is an order-1 weak approximation of the discrete update of SAM \eqref{sam:eq:SAM_Discr_Update}
\begin{align}\label{sam:eq:SAM_SDE_Simplified_Insights}
dX_t & = -\nabla \Tilde{f}^{\text{SAM}}(X_t) d t + \sqrt{\eta\left( \Sigma^{\text{SGD}}(X_t)+ \rho H_t \left( \Bar{\Sigma}(X_t) + \Bar{\Sigma}(X_t) ^{\top} \right) \right)}dW_t ,
\end{align}
where $H_t := \nabla^2 f(X_t)$ and $\Bar{\Sigma}(x)$ is defined as
\begin{align} \label{sam:eq:SAM_sigma_bar_Insights}
& \mathbb{E} \left[ \left( \nabla f\left(x\right) - \nabla f_{\gamma}\left(x\right) \right) \cdot \left( \E \left[\frac{\nabla f_{\gamma}(x) }{\lVert \nabla f_{\gamma}(x) \rVert_2} \right]- \frac{\nabla f_{\gamma}(x) }{\lVert \nabla f_{\gamma}(x) \rVert_2} \right)^{\top} \right], \nonumber
\end{align}
and $\Tilde{f}^{\text{SAM}}(x):= f(x) + \rho \mathbb{E} \left[ \lVert \nabla f_{\gamma}(x) \rVert_2\right].$

\end{corollary}

Corollary~\ref{sam:thm:SAM_SDE_Simplified_Insights} makes the comparison with SGD explicit. Relative to Eq.~\ref{sam:eq:SGD_Equation_Insights_main}, SAM changes both components of the continuous-time dynamics. The drift is no longer the gradient of the original loss, but that of the modified loss $f(x)+\rho \mathbb{E}\left[\lVert \nabla f_{\gamma}(x)\rVert_2\right]$. The diffusion is no longer determined only by the SGD covariance: it receives an additional curvature-dependent contribution through the Hessian $H_t$ and the fluctuations of the normalized stochastic gradient. Thus, the sharpness-aware perturbation affects not only the average direction of motion, but also the geometry of the noise. Figure~\ref{sam:fig:SDE_Valid} illustrates this point visually: the derived SDEs track the corresponding discrete optimizers both in parameter space and in loss.

\subsection{Comparison: USAM vs (DN)SAM}
\label{sam:subsec:Compare_SDE}
The analyses of the SDEs we derived (Eq.~\ref{sam:eq:USAM_SDE_Simplified_Insights}, Eq.~\ref{sam:eq:DNSAM_SDE_Insights}, and Eq.~\ref{sam:eq:SAM_SDE_Simplified_Insights}) reveal that all three algorithms are implicitly minimizing a regularized loss with an additional injection of noise (in addition to the SGD noise). While the regularized loss is $\frac{\rho}{2} \lVert \nabla f(x) \rVert^2_2$ for USAM, it is $ \rho \lVert \nabla f(x) \rVert_2$ (not squared) for DNSAM, and $\rho \mathbb{E} \left[ \lVert \nabla f_{\gamma}(x) \rVert_2\right]$ for SAM. Therefore, when the process is closer to a stationary point, the regularization is stronger for (DN)SAM while it is the opposite when it is far away.

Regarding the additional noise, we observe that it is \textit{curvature-dependent} as the Hessian appears in the expression of all volatility terms. Note that the sharper the minimum, the larger the noise contribution from the Hessian. This phenomenon is more extreme for DNSAM where the volatility is scaled by the inverse of the norm of the gradient which drives the volatility to explode as it approaches a critical point. Based on the SAM SDE, it is clear that the diffusion term is more regular than that of DNSAM (in the sense that the denominator does not vanish). Therefore, SAM is intrinsically less volatile than DNSAM near a critical point. In contrast, we note that the SAM dynamics exhibits more randomness than USAM, which in turn is noisier than SGD. These theoretical insights are validated experimentally in Section~\ref{sam:sec:experiments}. Therefore, it is intuitive that SAM and its variants are more likely to stop or oscillate in a flat basin and more likely to escape from sharp minima than SGD.

The role of $\rho$ is therefore two-sided. On one hand, larger values of $\rho$ increase the variance of the process, thus facilitating escape from sharper regions. On the other hand, they also increase the marginal importance of the factor $\frac{\rho}{2} \lVert \nabla f(x) \rVert^2_2$ (USAM), $ \rho \lVert \nabla f(x) \rVert_2$ (DNSAM), and $\rho \mathbb{E} \left[ \lVert \nabla f_{\gamma}(x) \rVert_2\right]$ (SAM). For sufficiently large $\rho$, this effect may overshadow the marginal relevance of minimizing $f$ and implicitly bias the optimizer toward points with small or vanishing gradients, including saddles and maxima. We study this pitfall in detail for the quadratic case in the next section and verify it experimentally in Section~\ref{sam:sec:experiments}. A detailed drift-diffusion summary is collected in Tables~\ref{sam:table:SDEComparisonDrift} and~\ref{sam:table:SDEComparisonDiff}.


\section{Behavior Near Saddles - Theory} \label{sam:sec:pitfalls}

Before studying the dynamics near critical points, we recall why saddle points are especially relevant in non-convex optimization. A critical point $x^\star$ satisfies $\nabla f(x^\star)=0$, so the first-order drift of gradient-based methods vanishes there, and the local behavior is governed by the Hessian $\nabla^2 f(x^\star)$. If this Hessian has both positive and negative eigenvalues, then $x^\star$ is a saddle point: the function curves upward along some directions and downward along others. In particular, a \emph{strict saddle} has at least one direction of negative curvature. Although such points are not local minima, they can still slow down first-order methods because the gradient can be arbitrarily small in their neighborhood. This phenomenon is central in non-convex optimization and machine learning, where high-dimensional losses may contain many nearly-flat or saddle-like regions~\citep{dauphin2014identifying,lee2016gradient,jin2017escape,Jin2021pgd,daneshmand2018escaping}.

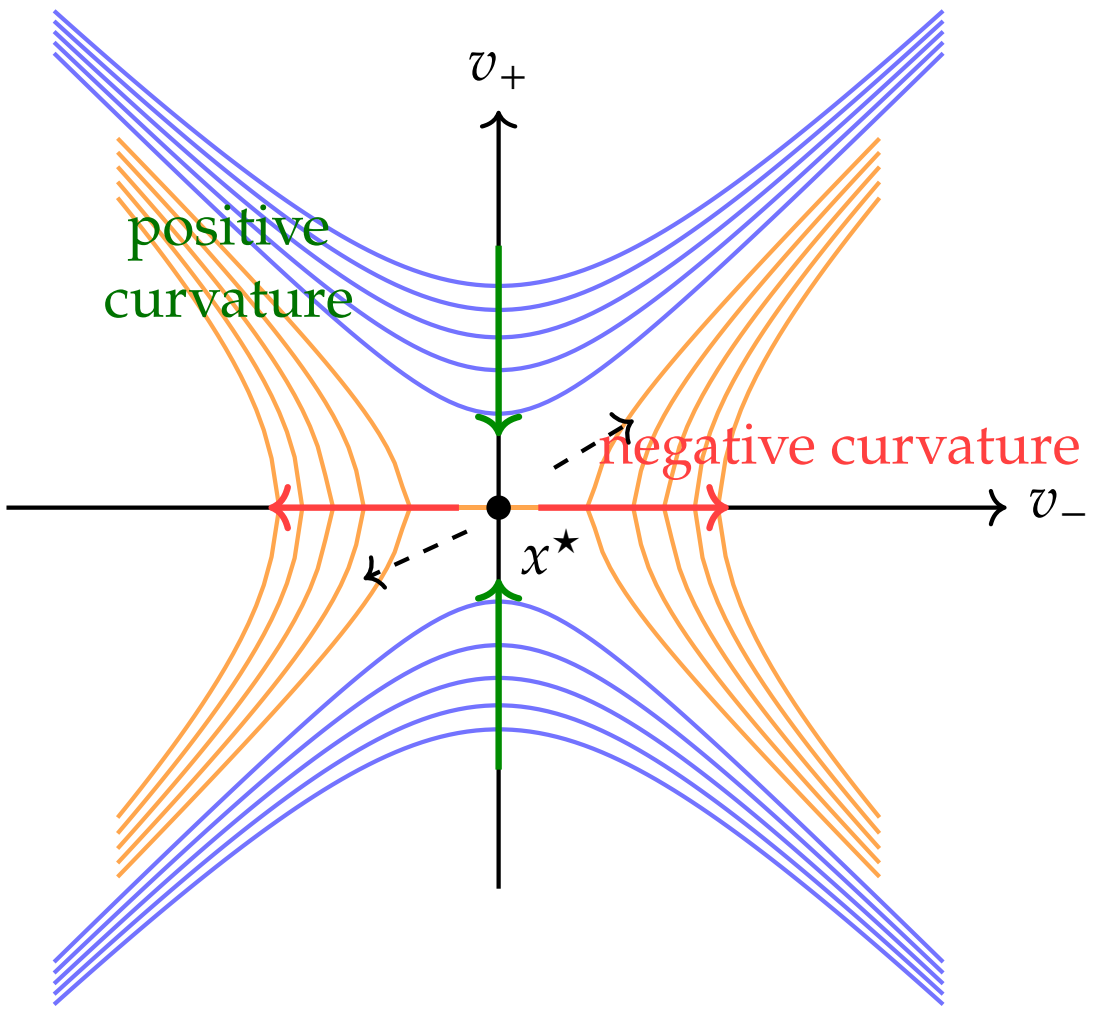
\begin{figure}[t]
    \centering
    \begin{tikzpicture}[scale=1.05]
        \draw[->, thick] (-3.1,0) -- (3.2,0) node[right] {$v_{-}$};
        \draw[->, thick] (0,-2.4) -- (0,2.5) node[above] {$v_{+}$};

        \foreach \a in {0.35,0.75,1.15,1.55,1.95} {
            \draw[blue!55, thick, domain=-2.8:2.8, samples=100]
                plot ({\x},{sqrt(\x*\x+\a)});
            \draw[blue!55, thick, domain=-2.8:2.8, samples=100]
                plot ({\x},{-sqrt(\x*\x+\a)});
            \draw[orange!70, thick, domain=-2.4:2.4, samples=100]
                plot ({\x},{sqrt(max(\x*\x-\a,0))});
            \draw[orange!70, thick, domain=-2.4:2.4, samples=100]
                plot ({\x},{-sqrt(max(\x*\x-\a,0))});
        }

        \filldraw[black] (0,0) circle (2pt) node[below right] {$x^\star$};

        \draw[->, very thick, red!75] (0.25,0) -- (1.45,0);
        \draw[->, very thick, red!75] (-0.25,0) -- (-1.45,0);
        \node[red!75] at (2.15,0.35) {negative curvature};

        \draw[->, very thick, green!55!black] (0,1.65) -- (0,0.45);
        \draw[->, very thick, green!55!black] (0,-1.65) -- (0,-0.45);
        \node[green!45!black, align=center] at (-1.7,1.55) {positive\\curvature};

        \draw[->, thick, dashed] (0.35,0.25) -- (0.85,0.55);
        \draw[->, thick, dashed] (-0.2,-0.15) -- (-0.85,-0.45);

    \end{tikzpicture}
    \caption{Schematic local geometry near a saddle point. At a critical point $x^\star$, the gradient vanishes and the local behavior is governed by the Hessian. Positive-curvature directions are locally attracting for gradient dynamics, whereas negative-curvature directions are repelling. In the mini-batch setting, stochastic fluctuations can help the iterates move toward directions of negative curvature and escape the saddle.}
    \label{fig:saddle_schematic}
\end{figure}

Figure~\ref{fig:saddle_schematic} illustrates the resulting local picture. Near a saddle, deterministic full-batch dynamics are driven by the curvature encoded in the Hessian: directions of positive curvature are locally attracting, whereas directions of negative curvature are locally repelling. Mini-batch methods introduce stochastic fluctuations around this deterministic motion, which can help the iterates discover directions of negative curvature and move away from the saddle. The purpose of the ODE and SDE models in this section is therefore to make this mechanism explicit for SAM and its variants: the ODEs describe the full-batch behavior, while the SDEs describe how mini-batch noise modifies the escape dynamics near saddle points.

 As a local model, we consider a quadratic loss of the form $f(x)=\frac12 x^{\top}H x$. Without loss of generality, we assume that the symmetric Hessian matrix $H$ is diagonal~\footnote{Recall that symmetric matrices can be diagonalized.} and denote its eigenvalues by $(\lambda_1,\dots,\lambda_d)$, where $\lambda_1 \geq \lambda_2 \geq \dots \geq \lambda_d$. If there are negative eigenvalues, we denote by $\lambda_{*}$ the largest negative eigenvalue.

\subsection{USAM ODE} \label{sam:subsec:USAM_ODE}

We study the deterministic dynamics of USAM on a quadratic, which is defined by
\begin{equation} \label{sam:eq:USAM_ODE_Quad_Insights}
dX_t= -H \left( I_d + \rho H \right)X_t dt \Rightarrow X^{j}_t = X^{j}_0 e^{-\lambda_j (1 + \rho \lambda_j)t}.
\end{equation}

From Eq.~\ref{sam:eq:USAM_ODE_Quad_Insights}, if all the eigenvalues of $H$ are positive, then for all $\rho>0$ we have
$X^{j}_t \overset{t \rightarrow \infty}{\rightarrow} 0$ for every $j \in \{1,\dots,d\}$; see Lemma~\ref{sam:lemma:USAM_Quad_PSD}. Moreover, since $e^{-\lambda_j(1+\rho\lambda_j)t}<e^{-\lambda_j t}$, this convergence to $0$ is faster for USAM than for the gradient flow. The more interesting case is when $H$ has negative eigenvalues: if $\rho$ is \textit{too large}, the deterministic dynamics of USAM may be attracted by a saddle or even a maximum.

\begin{lemma}[Informal Statement of Lemma~\ref{sam:lemma:USAM_Quad_Ind}]\label{sam:lemma:USAM_Quad_Ind_Insights}
Let $H$ have at least one strictly negative eigenvalue. Then, for all $\rho > -\frac{1}{\lambda_{*} }, \quad X^{j}_t \overset{t \rightarrow \infty}{\rightarrow} 0, \quad \forall j \in \{1, \dots, d \}$.
\end{lemma}

Therefore, if $\rho$ is not chosen appropriately, USAM might converge to $0\in \mathbb{R}^d$, even if it is a saddle point or a maximum, which is very \textit{undesirable}. Of course, we observe that if $\rho <-\frac{1}{\lambda_{*} }$, USAM will diverge from the saddle (or maximum), which is \textit{desirable}. Interestingly, we also notice that since $e^{-\lambda_j (1 + \rho \lambda_j)t}<e^{-\lambda_j t}$, USAM will escape the saddle but more slowly than the gradient flow.

\subsection{USAM SDE}

Based on Corollary~\ref{sam:thm:USAM_SDE_Simplified_Insights}, if we assume that $\Sigma^{\text{SGD}} = \varsigma^2 I_d$, the SDE of USAM on a quadratic is given by
\begin{equation} \label{sam:eq:SDE_USAM_Quad_Insights}
 dX_t = -H\left(I_d + \rho H\right)X_t dt + \left[(I_d+\rho H)\sqrt{\eta}\varsigma \right] dW_t. 
\end{equation}

\begin{theorem}[Stationary distribution - Theorem~\ref{sam:thm:USAM_stat_distr_quad_PSD} and Theorem~\ref{sam:thm:USAM_stat_distr_quad_Indef}]\label{sam:thm:stat_distr_quad_informal}
If all the eigenvalues of $H$ are positive, i.e.~$0$ is a minimum, we have that for any $\rho>0$, $\forall i \in \{ 1, \cdots, d \}$,  the stationary distribution of Eq.~\ref{sam:eq:SDE_USAM_Quad_Insights} is
\begin{align} \label{sam:eq:USAM_Stat_Distr_Insights}
P \left(x \right) = \sqrt{\frac{\lambda_i}{\pi \eta \varsigma^2 } \frac{1}{1 + \rho \lambda_i}} \exp \left[-\frac{\lambda_i}{\eta \varsigma^2 } \frac{1}{1 + \rho \lambda_i} x^2\right].
\end{align}
If there exists a negative eigenvalue, this formula does not, in general, parametrize a probability distribution. However, if $\rho > -\frac{1}{\lambda_{*}}$, Eq.~\ref{sam:eq:USAM_Stat_Distr_Insights} is still the stationary distribution of Eq.~\ref{sam:eq:SDE_USAM_Quad_Insights}, $\forall i \in \{ 1, \cdots, d \}$.
\end{theorem}

Theorem~\ref{sam:thm:stat_distr_quad_informal} states that when the origin is a saddle (or a maximum) and $\rho$ is small enough, the stationary distribution of USAM is divergent at infinity, meaning that the process will escape the bad critical point, which is desirable. In such a case, the escape from the saddle is, however, slower than SGD as the variance in the direction of negative eigenvalues, e.g., the escape directions, is smaller. However, if $\rho$ is too large, then the dynamics of the USAM SDE will oscillate around the origin even if this is a saddle or a maximum, which is undesirable. This is consistent with the results derived for the SDE of USAM in Section~\ref{sam:subsec:USAM_ODE}. There, we found that under the very same condition on $\rho$, the USAM ODE converges to $0$ even when it is a saddle or a maximum.

\subsection{SAM ODE}
We now provide insights on the dynamics of the SAM ODE on a quadratic with Hessian $H$:
\begin{equation}\label{sam:eq:SAM_ODE_Quad_Main}
dX_t = -H \left( I_d + \frac{\rho H}{\lVert H X_t \rVert} \right) X_t dt,
\end{equation}
\begin{lemma}[Lemma~\ref{sam:lemma:SAM_ODE_Converg}] \label{sam:lemma:SAM_ODE_Converg_Insights}
For all $\rho>0$, if $H$ is positive semidefinite (PSD), the origin is (locally) asymptotically stable. Additionally, if $H$ is not PSD and $\lVert H X_t \rVert \leq-\rho \lambda_{*}$, then the origin is still (locally) asymptotically stable.
\end{lemma}
Lemma~\ref{sam:lemma:SAM_ODE_Converg_Insights} demonstrates that USAM and SAM have completely different behaviors. For USAM, Lemma~\ref{sam:lemma:USAM_Quad_Ind_Insights} shows that selecting $\rho$ small enough would prevent the convergence towards a saddle or a maximum. In contrast, Lemma~\ref{sam:lemma:SAM_ODE_Converg_Insights} shows that for any value of $\rho$, if the dynamics of SAM is close enough to any critical point, i.e.~enters an attractor, it is attracted by it. We also observe that if $\rho \rightarrow 0$, this attractor reduces to a single point, i.e.~the critical point itself. Importantly, these theoretical insights are consistent with the experimental results of \citep{kaddour2022flat} that show how SAM might get stuck around saddles.

Finally, by comparing the ODE of USAM (Eq.~\ref{sam:eq:USAM_ODE_Quad_Insights}) with that of SAM, we observe that the dynamics of SAM is equivalent to that of USAM where the radius $\rho$ has been scaled by $\frac{1}{\lVert H X_t \rVert}$. In a way, while USAM has a fixed radius $\rho$, SAM has a \textit{time-dependent} radius $\frac{\rho}{\lVert H X_t \rVert}$ which is smaller than $\rho$ if the dynamics is far from the origin ($\lVert H X_t \rVert>1$) and larger when it is close to it ($\lVert H X_t \rVert<1$). Therefore, SAM converges to the origin more slowly than USAM when it is far from it and it becomes faster as it gets closer.

\subsection{(DN)SAM SDE}\label{sam:subsec:SAM_SDE_Quad}
We now provide insights on the dynamics of the DNSAM SDE on a quadratic with Hessian $H$.
\begin{remark}[Details in~\ref{sam:lemma:SAM_SDE_Converg}]\label{sam:lemma:SAM_SDE_Converg_Insights}
We observe that for all $\rho>0$, there exists an $\epsilon>0$ such that if $\lVert H X_t \rVert \in \left( \epsilon, -\rho \lambda_{*} \right) $, the dynamics of $X_t$ is attracted towards the origin. If the eigenvalues are all positive, the condition becomes $\lVert H X_t \rVert \in \left( \epsilon, \infty \right)$. On the contrary, if $\lVert H X_t \rVert<\epsilon$, then the dynamics is pushed away from the origin.
\end{remark}

This insight suggests that if DNSAM is initialized close enough to a quadratic saddle, it is attracted toward it, but is also repelled by it if it gets too close. This is due to the explosion of the volatility next to the origin. We expect that this observation extends to SAM as well, and it remains to be shown theoretically in future work. In the next section, we experimentally verify that the dynamics gets cyclically pulled to $0$ and pushed away from it, not only for the quadratic saddle but also for those of other models.

\vspace{-0.3cm}
\section{Experiments}\label{sam:sec:experiments}

The experiments serve two purposes. First, they check that the SDEs derived in Section~\ref{sam:sec:Insights} track the corresponding discrete algorithms. Second, they test the saddle behavior predicted by the quadratic analysis in Section~\ref{sam:sec:pitfalls}. For the latter, we use models whose saddle points are known or controlled, including linear autoencoders~\citep{kunin2019loss} and MLP landscapes~\citep{safran2018spurious}.

\subsection{Empirical Validation of the SDEs}\label{sam:subces:Exp_Val_SDE}

\begin{figure}%
    \centering
    \subfloat{{\includegraphics[width=0.49\linewidth]{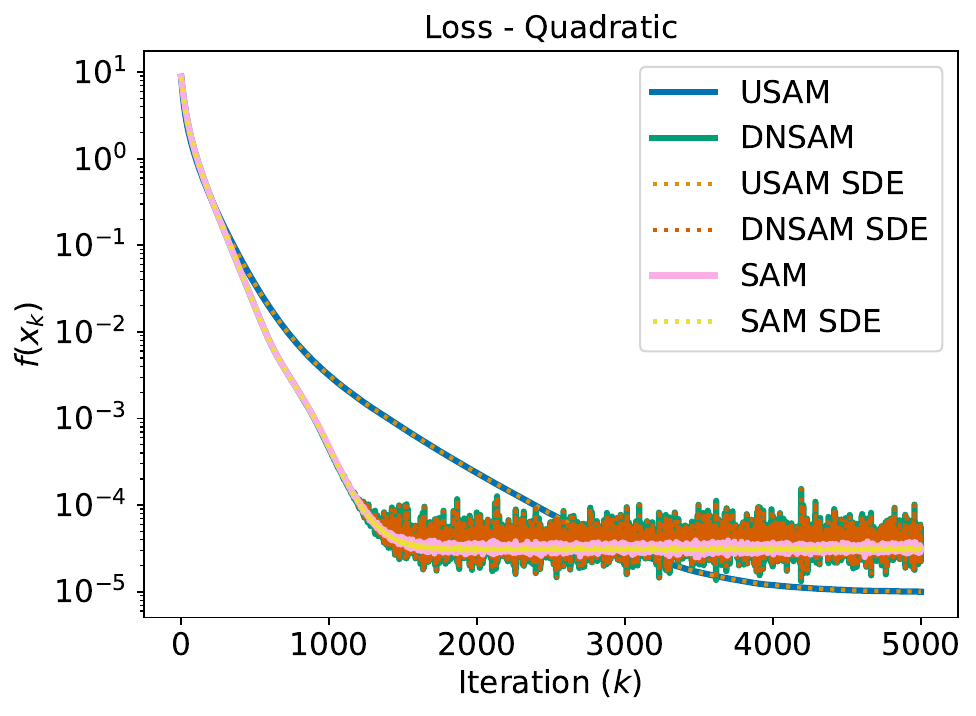} }}%
    \subfloat{{\includegraphics[width=0.49\linewidth]{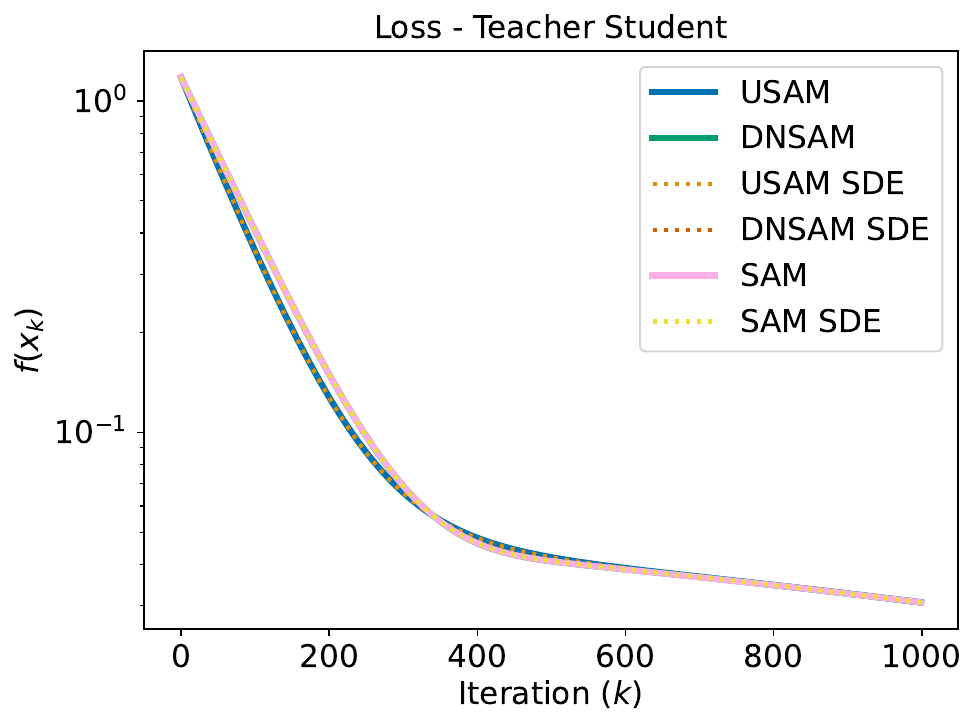} }} \\
    \subfloat{{\includegraphics[width=0.49\linewidth]{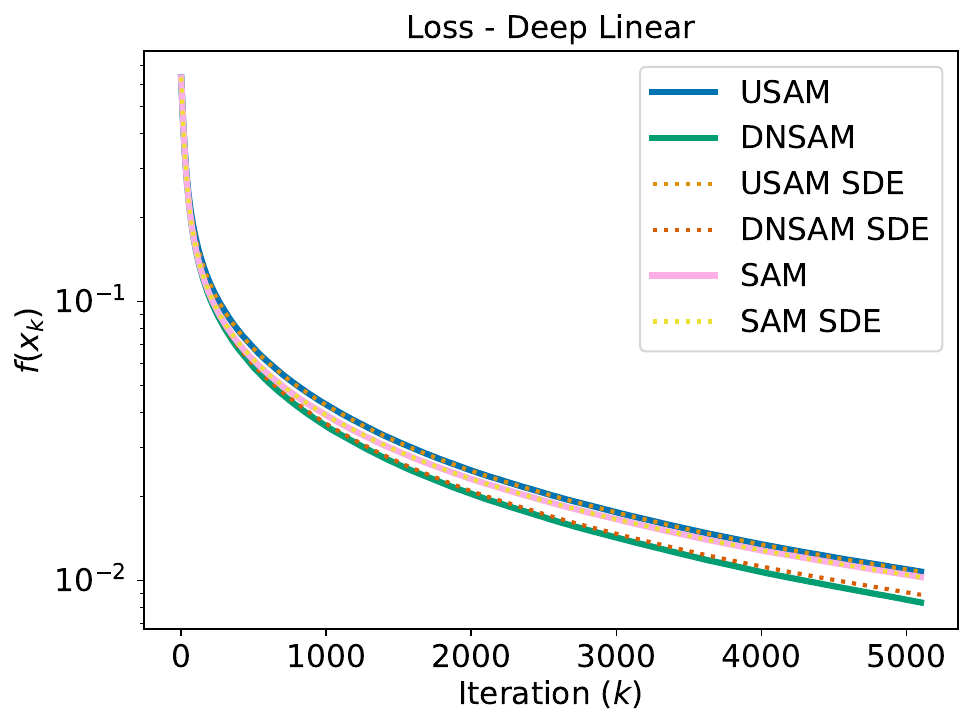} }}%
    \subfloat{{\includegraphics[width=0.49\linewidth]{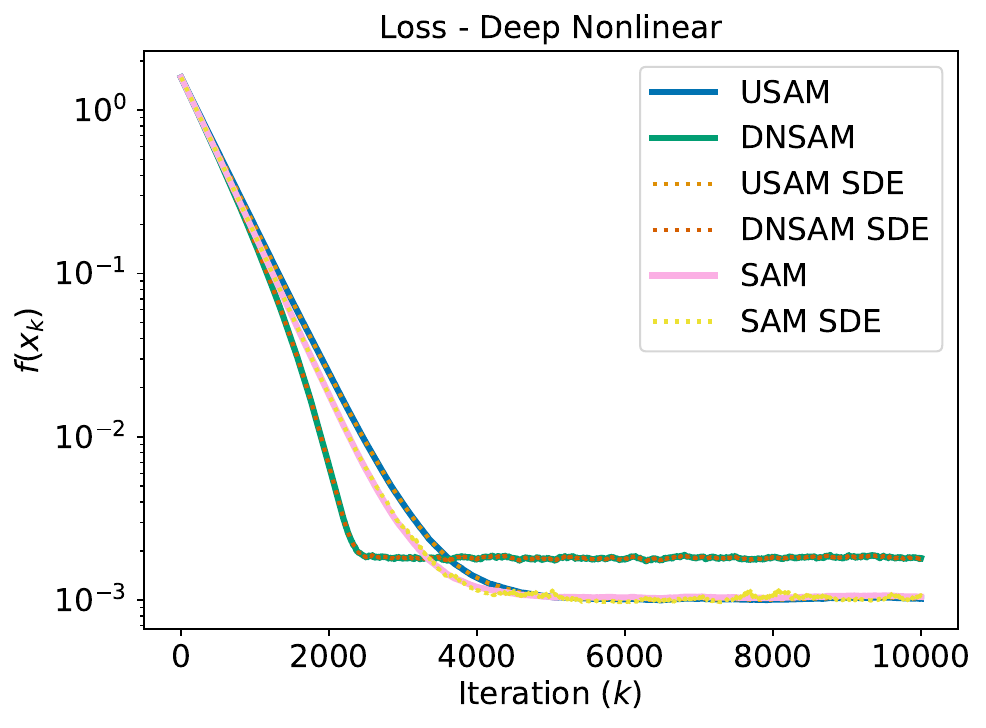} }}%
\caption[Loss-trajectory validation of the SDE approximations using $g_2$]{Loss-trajectory validation of the SDE approximations using the observable $g_2(x)=f(x)$. Each panel compares the discrete trajectories of USAM, DNSAM, and SAM with the corresponding SDE trajectories on a different problem: quadratic loss (top left), teacher-student model (top right), deep linear classifier (bottom left), and deep nonlinear classifier (bottom right). The close agreement between each optimizer and its SDE shows that the derived continuous-time models track not only aggregate approximation errors, but also the time evolution of the loss. In particular, the match supports the role of the additional drift and curvature-dependent diffusion terms in modeling the behavior of SAM and its variants.}
    \label{sam:fig:Verif_Loss}%
\end{figure}

\begin{figure}[H]%
    \centering
    \subfloat{{\includegraphics[width=0.49\linewidth]{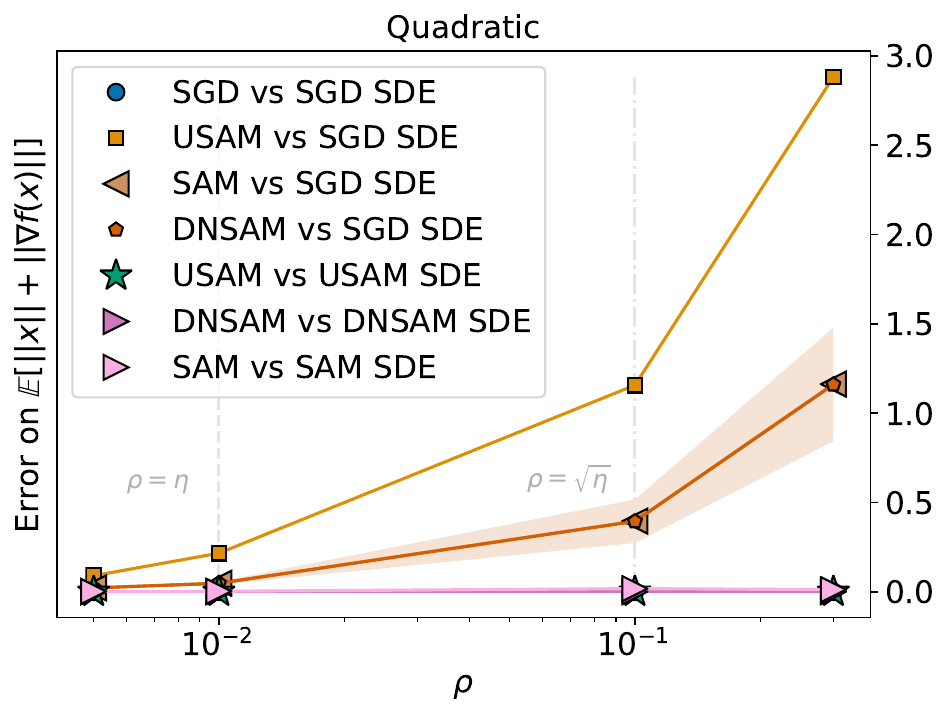} }}%
    \subfloat{{\includegraphics[width=0.49\linewidth]{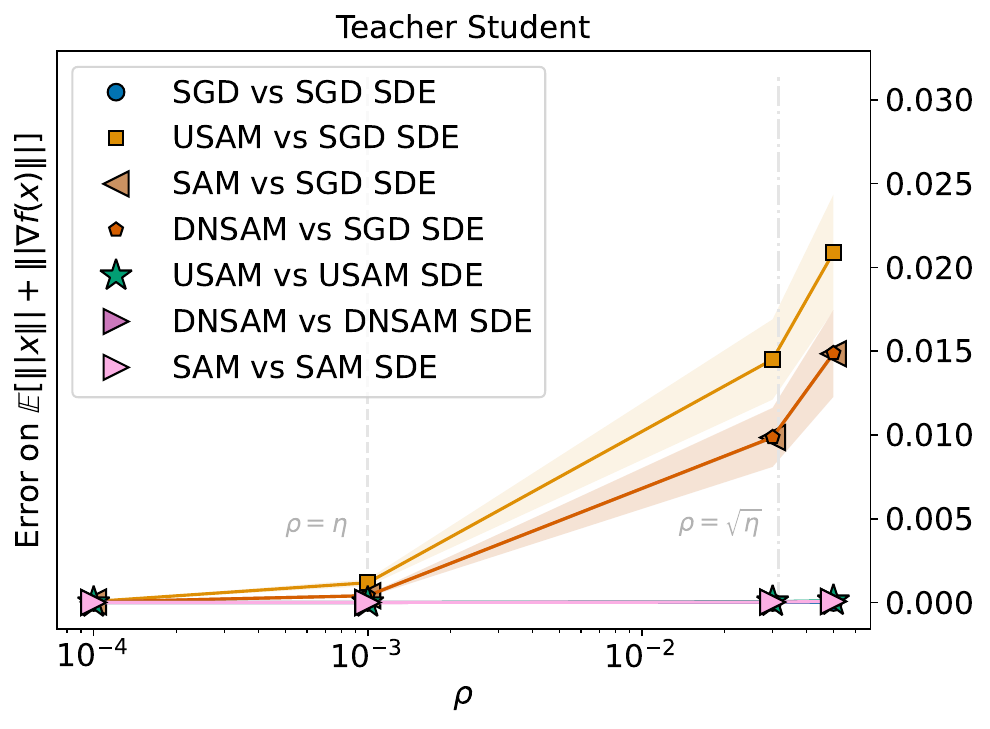} }} \\
    \subfloat{{\includegraphics[width=0.49\linewidth]{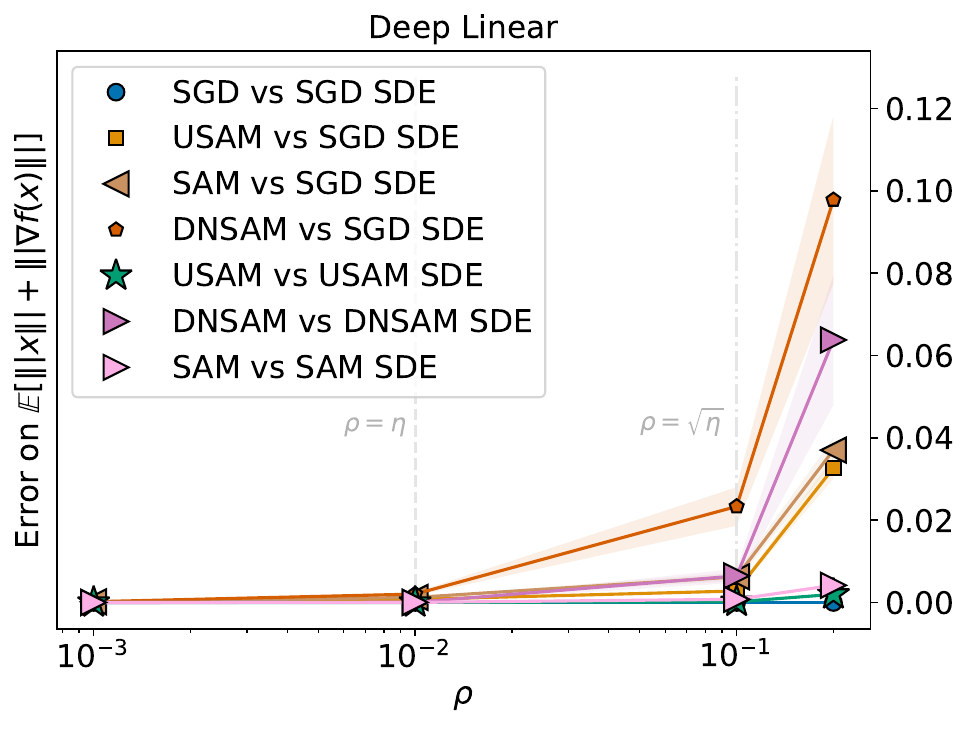} }}%
    \subfloat{{\includegraphics[width=0.49\linewidth]{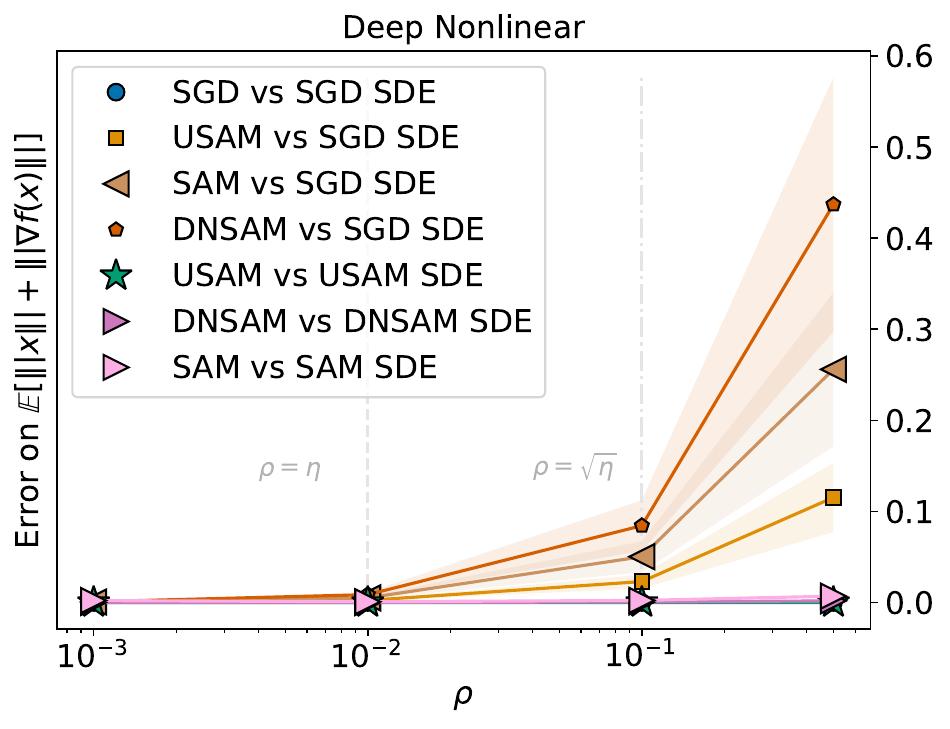} }}%
\caption[Validation of the SDE approximations using $g_1$ across values of $\rho$]{Validation of the SDE approximations using the observable $g_1(x)=\|x\|+\|\nabla f(x)\|$ as the perturbation radius $\rho$ varies. Each panel reports the trajectory-level approximation error between the discrete optimizer and a continuous-time model on a different problem: quadratic loss (top left), teacher-student model (top right), deep linear classifier (bottom left), and deep nonlinear classifier (bottom right). The curves compare two modeling choices: using the SGD SDE as a generic approximation for SAM-type methods, and using the SDE derived specifically for USAM, DNSAM, or SAM. For small $\rho$, all methods behave close to SGD, whereas for larger $\rho$ the algorithm-specific SDEs provide a substantially more accurate approximation. This supports the theoretical prediction that the sharpness-aware perturbation becomes visible in the drift and diffusion once $\rho$ is large enough and that our SDEs model the respective optimizers accurately.}
    \label{sam:fig:Verif_Rho}%
\end{figure}

We first experimentally validate the results of Corollary~\ref{sam:thm:USAM_SDE_Simplified_Insights}, Corollary~\ref{sam:thm:SAM_SDE_Simplified_Insights}, and Theorem~\ref{sam:thm:DNSAM_SDE_Insights}. To do so, we use two different observables in the sense of Chapter~\ref{chap:background}, namely $g_1(x):= \lVert x \rVert + \lVert \nabla f(x) \rVert$ and $g_2(x):= f(x)$. We test on four models. The first model is a convex quadratic landscape. The second task is a classification one on the Iris Database \citep{Dua:2019} using a linear MLP with $1$ hidden layer. The third is a classification task on the Breast Cancer Database \citep{Dua:2019} using a nonlinear MLP with $1$ hidden layer. The fourth is a Teacher-Student model where the Teacher is a linear MLP with $20$ hidden layers and the Student is a nonlinear MLP with $20$ hidden layers. Figure~\ref{sam:fig:Verif_Rho} uses the first metric $g_1(x)$ to measure the maximum absolute error (across the whole trajectory) of the SDEs of SGD, USAM, DNSAM, and SAM in approximating the respective discrete algorithms. Additionally, we plot the

 \noindent same error if we were to use the SDE of SGD to model/approximate the discrete iterates of SAM and its variants. We observe that when $\rho = \eta$, the absolute error is small in all cases, meaning that all the discrete iterates and SDEs behave essentially in the same way. This supports our claim that if $\rho = \mathcal{O}(\eta)$, the SDE of SGD is a good model for USAM, DNSAM, and SAM (Theorem~\ref{sam:thm:USAM_SGD}, Theorem~\ref{sam:thm:DNSAM_SGD}, and Theorem~\ref{sam:thm:SAM_SGD}). When $\rho = \sqrt{\eta}$, we see that the derived SDEs correctly approximate the respective discrete algorithms, while the SDE of SGD has a significantly larger relative error, which validates the results of Corollary~\ref{sam:thm:USAM_SDE_Simplified_Insights}, Theorem~\ref{sam:thm:DNSAM_SDE_Insights}, and Corollary~\ref{sam:thm:SAM_SDE_Simplified_Insights}. Although we do not have any theoretical guarantee for larger $\rho$, we observe empirically that the modeling error is still rather low. Finally, Figure~\ref{sam:fig:Verif_Loss} shows the evolution of the metric $g_2(x):= f(x)$ for the different algorithms. We notice that all the SDEs match the respective algorithms. An additional ablation in Appendix~\ref{sam:appendix:ImportanceCovariance} shows that omitting the correct diffusion terms in the USAM SDE Eq.~\ref{sam:eq:USAM_SDE_Insights} and the DNSAM SDE Eq.~\ref{sam:eq:DNSAM_SDE_Insights} leads to less accurate models. This supports the point that the curvature-dependent diffusion terms are part of the mechanism, not merely proof artifacts.

\begin{figure}
    \centering
\includegraphics[width=0.7\linewidth]{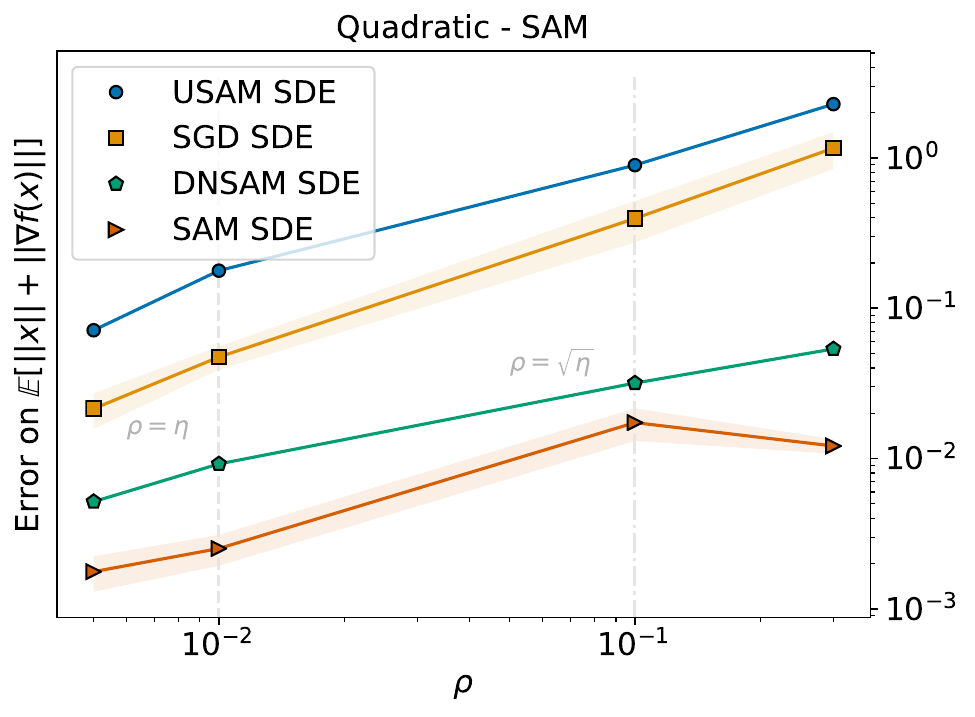}
\caption{Quadratic validation of SDE proxies for SAM as the perturbation radius $\rho$ varies. The plot reports the trajectory-level error in the observable $g_1(x)=\|x\|+\|\nabla f(x)\|$ when SAM is modeled by the USAM, DNSAM, SAM, or SGD SDE. DNSAM provides the closest proxy among the alternatives shown.}
\label{sam:fig:SAM_Best_Approx}
\end{figure}

Finally, Figure~\ref{sam:fig:SAM_Best_Approx} shows that, in the Quadratic case, DNSAM results in a much closer approximation to SAM than other SDEs. Based on this observation and the analyses of Section~\ref{sam:sec:pitfalls}, we conclude that DNSAM is a better proxy than USAM for theoretically studying SAM. However, DNSAM is still not recommended as a practical algorithm since its update rule requires the calculation of the full gradient, see Eq.~\ref{sam:eq:DNSAM_Discr_Update}.

\vspace{-3mm}
\paragraph{Interplay between noise, curvature, $\rho$, and suboptimality.} Next, we check how the parameter $\rho$ and the curvature (measured by the trace operator of the Hessian) influence the noise of the stochastic process and its suboptimality. These insights substantiate the intuition that SAM and its variants are more likely to escape sharp minima faster than SGD.

First of all, we fix the value of $\rho$ as well as a diagonal Hessian $H$ with random positive eigenvalues. Then, we study the loss for SGD, USAM, DNSAM, and SAM as they optimize a convex quadratic loss of increasingly larger curvature (i.e., larger Hessian magnitude). We observe that DNSAM exhibits a loss that is orders of magnitude larger than that of SGD, with more variance, and even more so as the curvature increases. Note that SAM behaves similarly to DNSAM, but with less variance. Finally, USAM exhibits a similar pattern but less pronounced. All the observations are consistent with the insights gained from the covariance matrices in the respective SDEs. For details, we refer the reader to Figure~\ref{sam:fig:SAM_SGD_Hessian_Noise}, Figure~\ref{sam:fig:USAM_SGD_Hessian_Noise}, and Figure~\ref{sam:fig:True_SAM_SGD_Hessian_Noise} in the Appendix.

In a similar experiment, we fix the Hessian as above and study the loss as we increase $\rho$. Once again, we observe that DNSAM exhibits a larger loss with more variance, and this is increasingly clear as $\rho$ increases. Similar observations can be made for SAM and USAM. For details, we refer the reader to Figures~\ref{sam:fig:SAM_SGD_Rho_Noise},~\ref{sam:fig:True_SAM_SGD_Rho_Noise}, and~Figure~\ref{sam:fig:USAM_SGD_Rho_Noise} in the Appendix.

Finally, we note that SAM and its variants exhibit an additional implicit curvature-induced noise compared to SGD. This leads to increased suboptimality as well as a higher likelihood of escaping sharp minima. We provide an additional justification for this phenomenon in Observation~\ref{sam:observation:subopt}.

\begin{figure}%
    \centering
    \subfloat{{\includegraphics[width=0.49\linewidth]{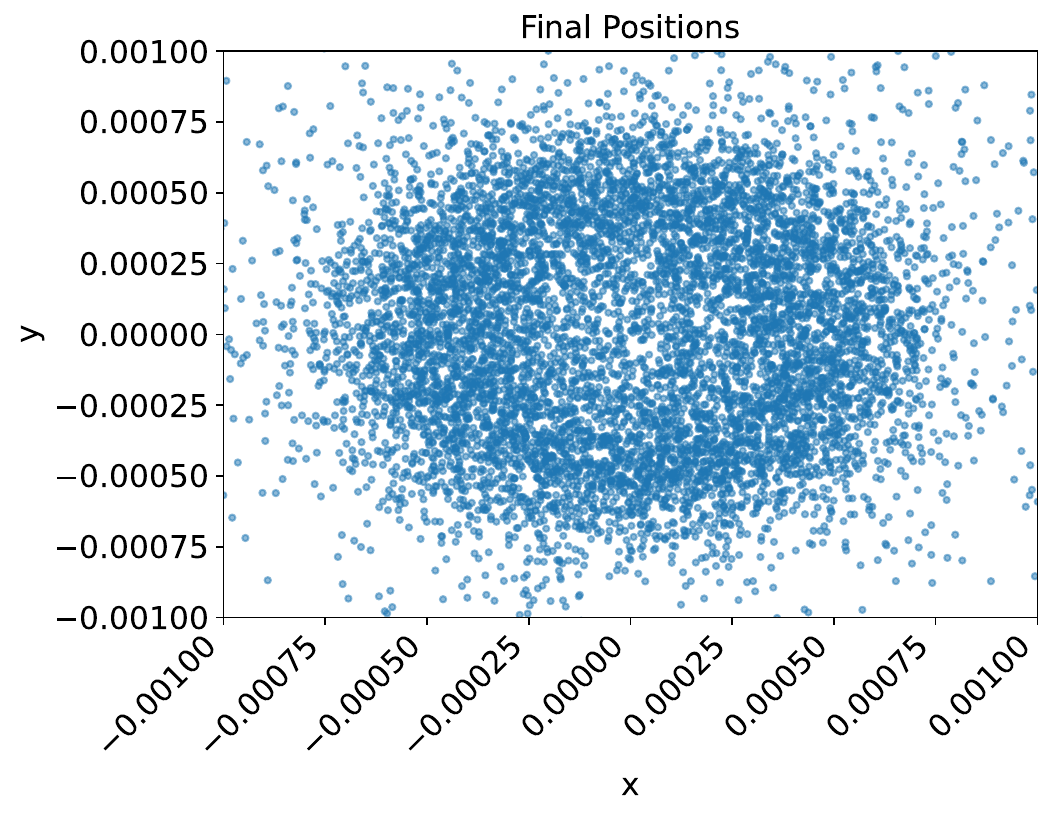} }}%
    \subfloat{{\includegraphics[width=0.49\linewidth]{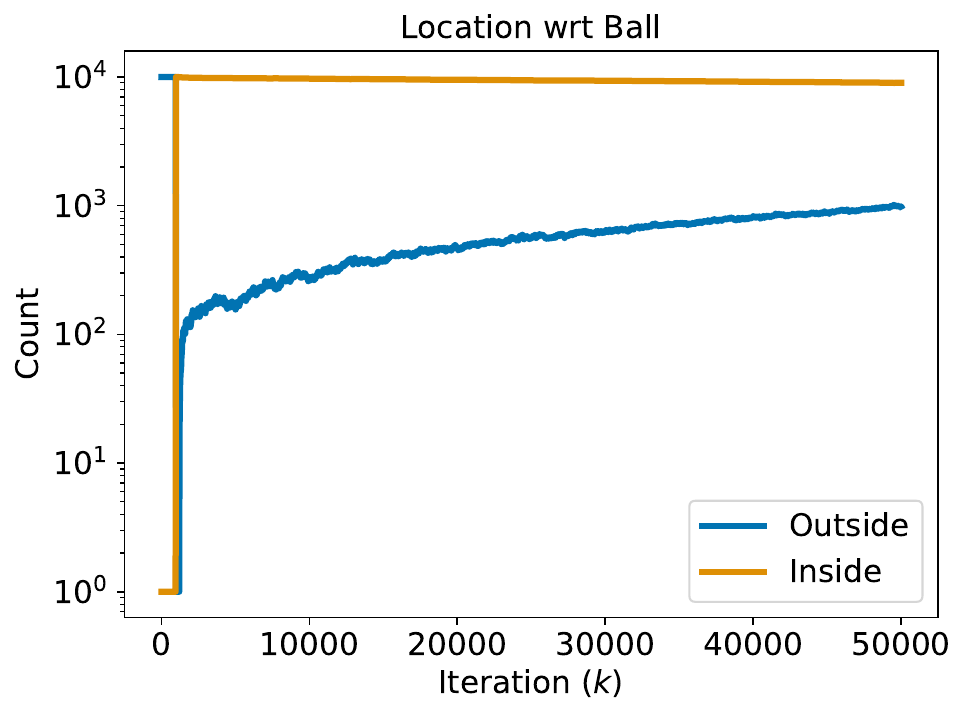} }} \\
    \subfloat{{\includegraphics[width=0.49\linewidth]{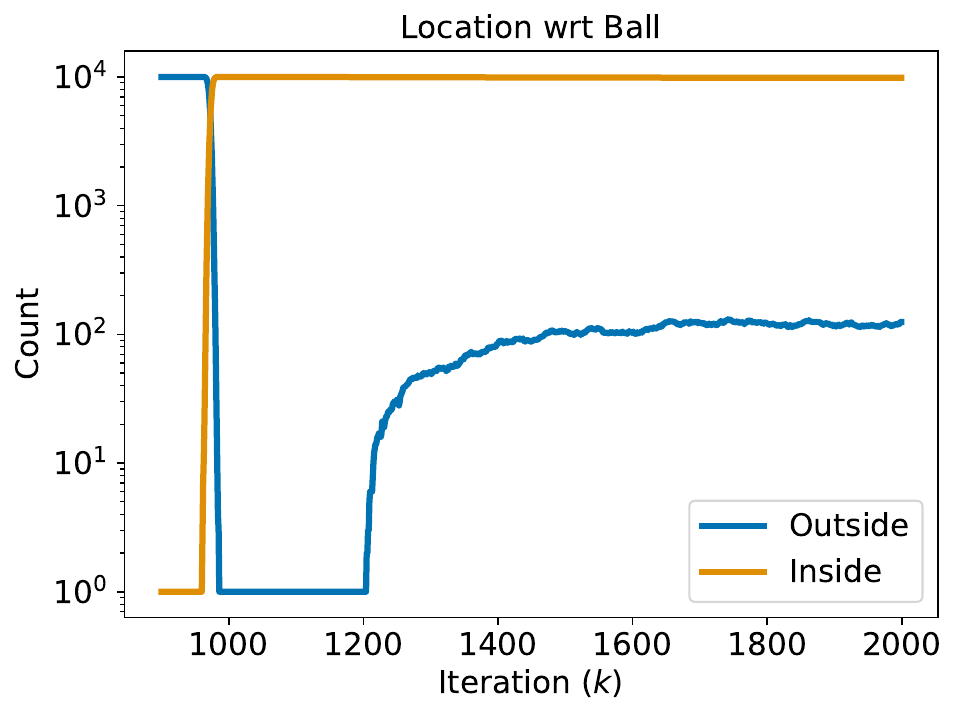} }}%
    \subfloat{{\includegraphics[width=0.49\linewidth]{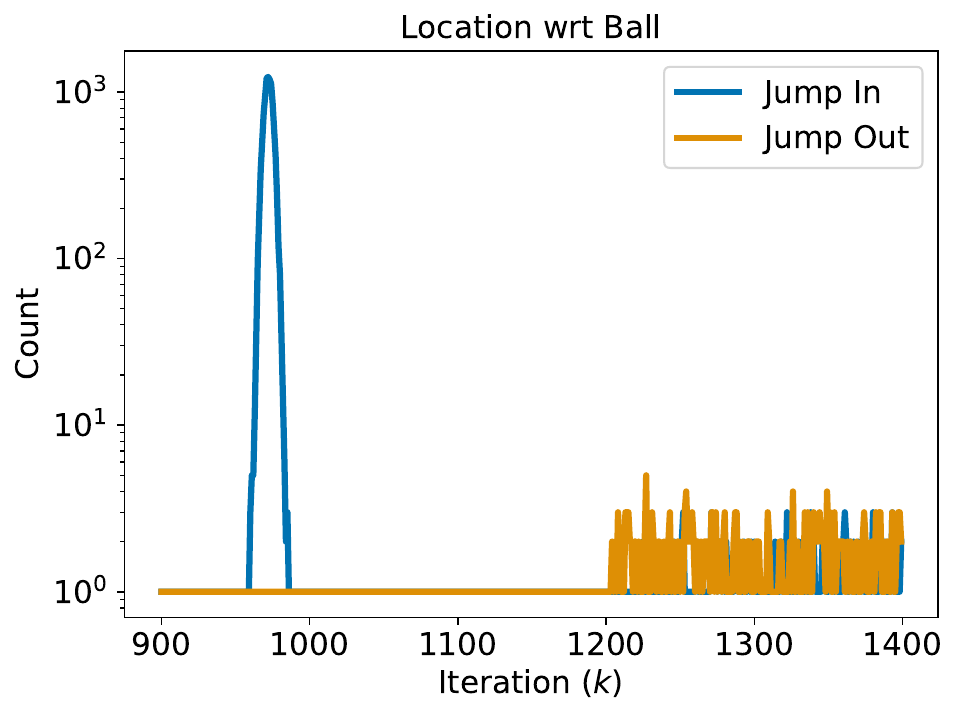} }}%
    \caption{Quadratic Saddle - Top-Left: The distribution of points is less dense near the origin; Top-Right: Number of trajectories outside a small ball around the origin increases over time; Bottom-Left: All the trajectories eventually enter the ball and then start exiting it; Bottom-Right: There is a constant oscillation of points in and out of the ball.}%
    \label{sam:fig:SAM_Saddle_StatDistr}%
\end{figure}

\vspace{-0.2cm}
\subsection{Behavior Near Saddles}\label{sam:subces:Exp_Saddle}

In this section, we study the behavior of SAM and USAM in the full-batch setting, together with perturbed-gradient variants PSAM, DNSAM, and PUSAM in the stochastic setting. These auxiliary variants are used only as diagnostic baselines for the saddle experiments; their exact updates are collected in Table~\ref{sam:table:AlgoComparison}.

\vspace{-0.2cm}
\paragraph{Quadratic Landscape.} We first empirically verify the insight gained in Section~\ref{sam:subsec:SAM_SDE_Quad} -- the dynamics of DNSAM is attracted to the origin, but if it gets too close, it is repelled. For a quadratic saddle, in Figure~\ref{sam:fig:SAM_Saddle_StatDistr} we show the distribution of $10^{5}$ trajectories after $5 \cdot 10^{4}$ iterations. These are distributed symmetrically around the origin but the concentration is lower close to it. While this is intuitive for the convex case (see Figure~\ref{sam:fig:SAM_Convex_StatDistr} in Appendix), it is surprising for the saddle case: our insights are fully verified. The second and third images of Figure~\ref{sam:fig:SAM_Saddle_StatDistr} show that all the trajectories are initialized outside of a certain ball around the origin, and then they get pulled inside it. Then, we see that the number of points outside this ball increased again, and the rightmost image shows the number of points jumping in and out of it. This shows that there is a cyclical dynamics towards and away from the origin. Of course, all the points eventually escape the saddle, but much more slowly than what would happen under the dynamics of SGD, where the trajectories would not even get close to the origin in the first place. The additional quadratic experiments in Figure~\ref{sam:fig:SAM_Saddle_Escape} support the same picture: when initialized in an escaping direction, full-batch SAM is attracted by the saddle, PSAM escapes more slowly than SGD, and DNSAM can escape when it is close enough to the origin to experience a volatility spike. More details are given in Appendix~\ref{sam:appendix:quadratic}.

\begin{figure}%
    \centering
    \subfloat{{\includegraphics[width=0.49\linewidth]{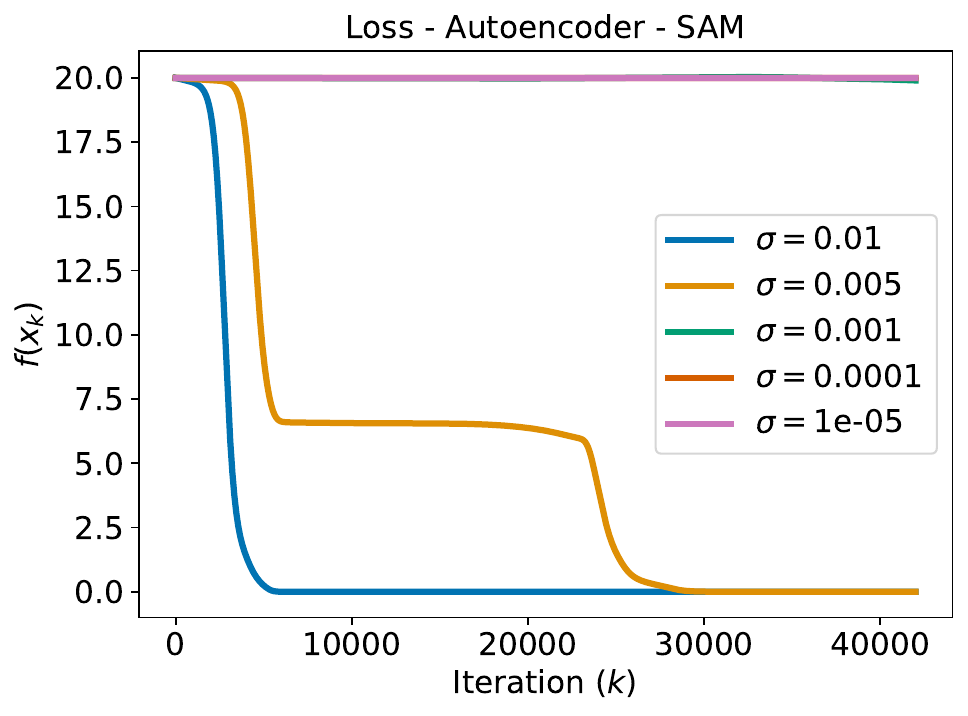} }}%
    \subfloat{{\includegraphics[width=0.49\linewidth]{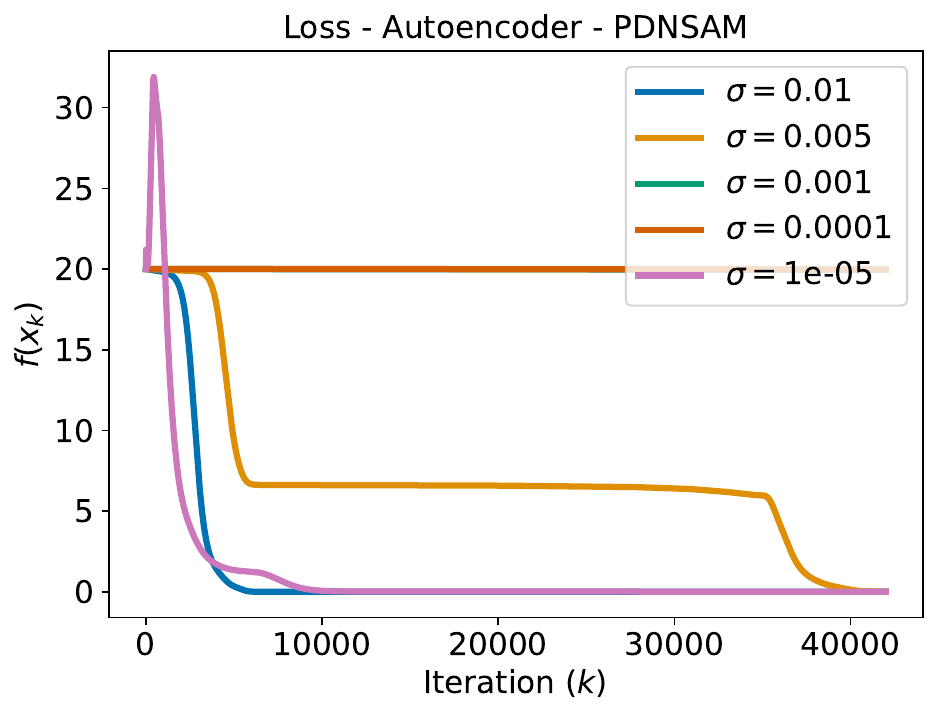} }} \\
    \subfloat{{\includegraphics[width=0.49\linewidth]{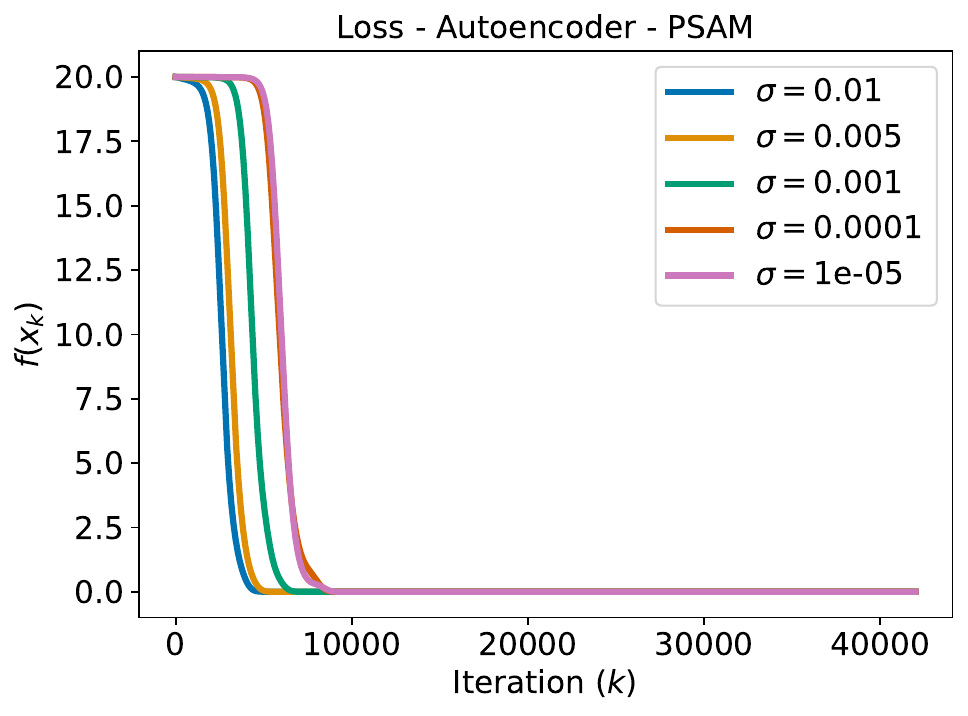} }}
    \subfloat{{\includegraphics[width=0.49\linewidth]{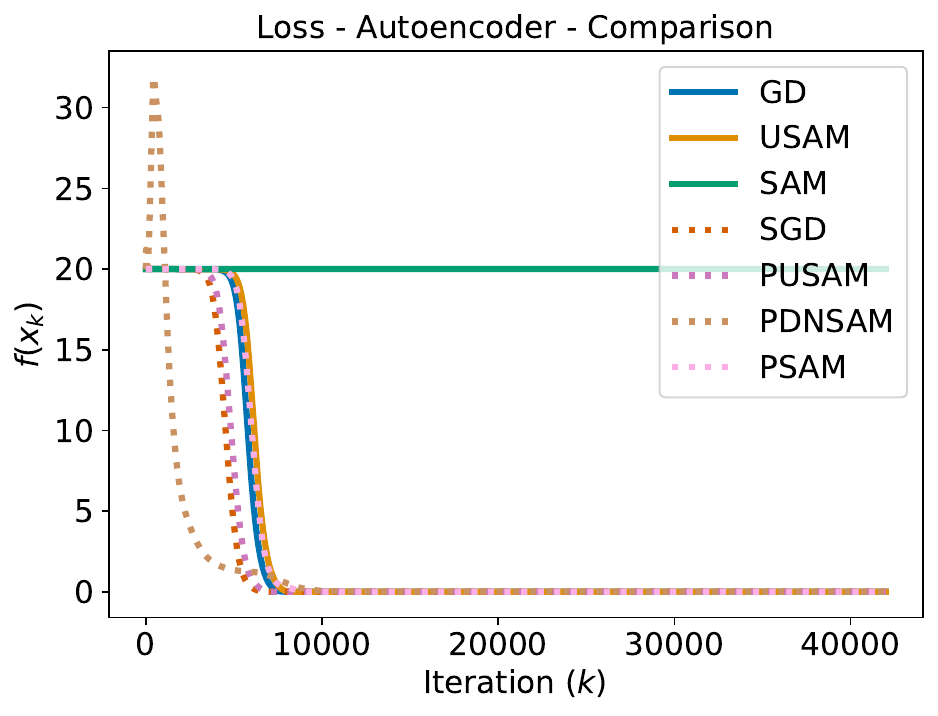} }}%
    \caption{Saddle escape in the linear autoencoder. The initialization scale $\sigma$ controls the distance from the saddle at the origin. \textbf{Top-left:} SAM becomes slower as $\sigma$ decreases and can remain trapped when initialized too close. \textbf{Top-right:} PDNSAM can escape from extremely small initializations because of a volatility spike. \textbf{Bottom-left:} PSAM shows the same qualitative trapping behavior as SAM. \textbf{Bottom-right:} comparison at small $\sigma$, where PDNSAM escapes fastest while SAM remains stuck near the saddle.}%
    \label{sam:fig:SAM_Autoencoder}%
\end{figure}

\vspace{-2mm}
\paragraph{Linear Autoencoder.} Inspired by the insights gained so far, we study the behavior of SAM when it is initialized close to the saddle present at the origin of the linear autoencoder introduced by~\citet{kunin2019loss}. The top-left of Figure~\ref{sam:fig:SAM_Autoencoder} shows the evolution of the loss as we optimize it with SAM starting from different starting points closer and closer to the saddle at the origin. The scalar $\sigma$ parametrizes how close the initialization is to the origin. We observe that when SAM starts sufficiently far from it ($\sigma \geq 0.005$), it optimizes immediately, while the closer it is initialized to it, the more it stays around it, up to not being able to move at all ($\sigma \leq 0.001$). Regarding DNSAM, in the top-right figure, we observe the same behavior, apart from one case: if it is initialized sufficiently close to the origin, instead of getting stuck there, it jumps away following a spike in volatility. By contrast, PSAM behaves more like SAM and is slower in escaping if $\sigma$ is lower. The bottom-right of Figure~\ref{sam:fig:SAM_Autoencoder} shows the comparison with other optimizers: SAM does not optimize the loss while the other optimizers do. These findings are consistent with the quadratic experiments in Figure~\ref{sam:fig:SAM_Saddle_Escape}. Appendix~\ref{sam:appendix:embedded} reports an analogous experiment on the embedded saddle landscape of~\citet{lucchi2022fractional}, while Appendix~\ref{sam:appendix:autoencoder} gives the additional autoencoder details. In both cases, the observed behavior follows the suboptimality patterns predicted by the theory.

\section{Conclusion}\label{sam:sec:conclusion}

This chapter used SAM as the first concrete test case for the SDE viewpoint developed in Chapter~\ref{chap:background}. Starting from the discrete updates of USAM, DNSAM, and SAM, the derived SDEs separate two effects that are difficult to disentangle directly in discrete time: the drift identifies the effective loss followed on average, while the diffusion identifies how mini-batch noise is reshaped by the algorithm.

In the moderate-radius regime $\rho=\mathcal{O}(\sqrt{\eta})$, the SAM perturbation changes both components. The drift contains an implicit gradient-norm regularization: USAM, DNSAM, and SAM induce different regularizers, and these differences become especially important near critical points. At the same time, the diffusion contains Hessian-dependent terms, so the stochastic fluctuations become larger in high-curvature regions. This gives a continuous-time explanation for SAM's flat-minima bias: sharp regions are disfavored both by the modified average motion and by the geometry of the noise.

The same mechanism also exposes a limitation. Since the regularizers favor small gradients, SAM-like methods may spend time near critical points that are not minima. The quadratic analysis makes this precise: USAM can be attracted to saddles or maxima when $\rho$ is too large, while SAM and DNSAM can be pulled toward saddle regions and escape only slowly through the stochastic component. DNSAM is not proposed as a practical optimizer, but it is useful diagnostically because it behaves more like SAM than USAM near saddles and has a more comparable noise structure.

Thus, the chapter turns the informal claim that SAM favors flatter minima into a drift-diffusion mechanism, while also showing that the same mechanism can produce saddle-related failure modes. Chapter~\ref{chap:minimax} keeps the same drift-diffusion lens but moves from scalar minimization to minimax optimization, where the dynamics are governed by vector fields and rotational components rather than by a single loss landscape.


\chapter[Minimax: Implicit Regularization and Speed--Performance]{Minimax: Implicit Regularization and the Speed--Performance Trade-Off}
\label{chap:minimax}

\noindent\hfill
\begin{minipage}{0.78\textwidth}
\small\itshape \setlength{\parskip}{0.45em}

\textnormal{\textbf{Me:}} ``Ouch. I made a sign mistake. I wrote SAM with a downhill look-ahead.''

\textnormal{\textbf{Jim:}} \textnormal{\ldots}

\textnormal{\textbf{Me:}} ``The weird part is that this is actually a thing in minimax.''

\textnormal{\textbf{Jim:}} \textnormal{\ldots}

\textnormal{\textbf{Me:}} ``They call it extragradient.''

\textnormal{\textbf{Jim:}} \textnormal{\ldots}

\textnormal{\textbf{Me:}} ``Fine. Let me write a paper...''
\end{minipage}

\vspace{1.25em}


While Chapter~\ref{chap:sam} studied how an optimizer modifies the geometry of a scalar potential, this chapter asks what the same SDE viewpoint reveals when the dynamics are governed by a vector field. Minimax optimization is a natural language for games, robustness, and modern generative modeling, but its dynamics differ sharply from those of standard minimization. A saddle-point method must balance two players whose gradients act in conflicting directions, and this interaction often creates rotational behavior that is hard to understand from discrete-time recursions alone. To address the optimization challenges posed by such minimax problems, the literature has proposed several specialized optimizers---including Stochastic Gradient Descent-Ascent (SGDA), Stochastic Extragradient (SEG), and Stochastic Hamiltonian Gradient Descent (SHGD)---whose stochastic behavior is not easily compared within a single framework.

This chapter closes Part~\ref{part:geometry} by extending the SDE viewpoint of Chapter~\ref{chap:sam} from minimization to minimax dynamics. We derive SDE approximations for SGDA, SEG, and SHGD, and prove that they are weak approximations of the corresponding discrete algorithms. Reading the drift and diffusion separates the mechanisms introduced by the different methods: SEG adds an implicit vector-field regularization that stabilizes rotational dynamics, whereas SHGD uses explicit curvature information through the Hamiltonian. The same continuous-time representation also makes the interaction between curvature, noise, and the extra-step parameter explicit. In bilinear and generalized games, It\^o calculus then yields closed-form dynamics and convergence conditions, turning the comparison between SEG and SHGD into a quantitative speed--performance trade-off.

\begin{guidingbox}
\textbf{Question.} How do extra-gradient and Hamiltonian-gradient corrections change stochastic minimax dynamics?

\textbf{Answer.} The SDEs show that SEG modifies the effective vector field through an implicit stabilizing correction and changes the noise through the extra step. In contrast, SHGD injects curvature explicitly through the Hamiltonian. This makes it possible to compare their convergence speed and asymptotic variance within the same framework.

\textbf{Reader payoff.} The chapter shows that the SDE framework is not restricted to potential landscapes or ordinary minimization. It gives the reader a common language for comparing stochastic methods whose discrete updates involve rotation, noise, and curvature in non-potential dynamics.
\end{guidingbox}

\paperbasedon{Monzio Compagnoni et al., \textit{SDEs for Minimax Optimization} (AISTATS 2024)}{Appendix~\ref{app:minimax}}

\section{Introduction} \label{mm:sec:intro}

This chapter applies the SDE toolkit of Chapter~\ref{chap:background} to minimax optimization. Minimax and saddle-point formulations are one of the standard mathematical languages for modeling decisions made under opposition, uncertainty, or strategic interaction. They have a long history in statistical decision theory and game theory, where the goal is to choose a decision or strategy that performs well against a worst-case adversary or against another strategic player~\citep{wald1950statistical,vonNeumann1928theory,nash1951noncooperative}. They also arise naturally in optimization through Lagrangian saddle-point formulations and robust optimization, where primal variables are optimized against dual variables, constraints, or uncertainty sets~\citep{rockafellar1970convex,benTal2009robust}.

In modern machine learning, minimax formulations are no longer peripheral. Robust and distributionally robust learning explicitly optimize performance under worst-case perturbations or data distributions~\citep{sinha2018certifying}; adversarial training can be written as an inner maximization over input perturbations followed by an outer minimization over model parameters~\citep{madry2018towards}; and generative adversarial networks train a generator and a discriminator through an adversarial objective~\citep{goodfellow2014generative,arjovsky2017wasserstein,gidel2018variational}. These examples share an algorithmic feature that is absent from ordinary scalar minimization: the training dynamics are not generally governed by the gradient of a single potential. One variable is pushed in a descent direction, another in an ascent direction, and the resulting descent-ascent vector field may contain rotational components. Consequently, even simple bilinear games can make gradient descent-ascent cycle rather than converge. This is why minimax optimization calls for methods, such as extragradient and Hamiltonian-gradient schemes, that modify the underlying vector field rather than merely follow a noisy descent direction. We consider finite-sum minimax problems of the form
\begin{equation}
\min_{x \in \mathcal{X}} \max_{y \in \mathcal{Y}} \left[ f(x,y) := \frac{1}{N} \sum_{i=1}^N f_i(x,y) \right],
\label{mm:eq:empirical_loss}
\end{equation}
where $f,f_i: \mathcal{X} \times \mathcal{Y} \to \R$ for $i=1,\dots,N$, and the goal is to find optimal saddle points $(\mathrm{x}^*, \mathrm{y}^*)$ such that
\begin{equation*}
    f\left(\mathrm{x}^*, \mathrm{y}\right) \leq f\left(\mathrm{x}^*, \mathrm{y}^*\right) \leq f\left(\mathrm{x}, \mathrm{y}^*\right) \quad \forall \mathrm{x} \in \mathcal{X}, \quad \forall \mathrm{y} \in \mathcal{Y}.
\end{equation*}
Rather than dealing with $x$ and $y$ separately, it is convenient to collect the two ``players'' into the variable $z=(x,y)$ and to define the descent-ascent vector field
\begin{align}
    F_{\gamma}(z) = F_{\gamma}(x,y) := (\nabla_x f_{\gamma}(x,y),-\nabla_y f_{\gamma}(x,y)).
\end{align}
As in Chapter~\ref{chap:background}, for a mini-batch $\gamma$ we write $f_{\gamma}$ for the empirical loss restricted to that mini-batch, so that $\nabla_x f_{\gamma}$ and $\nabla_y f_{\gamma}$ are the corresponding stochastic gradients with respect to the two variables. With this notation, Stochastic Gradient Descent-Ascent (SGDA) is simply
\begin{align} \label{mm:eq:SGDA_Discr_Update}
z_{k+1} = z_k - \eta F_{\gamma_k }(z_k).
\end{align}
Unfortunately, it is known that both GDA and SGDA do not converge on relatively simple landscapes such as $f(x,y) = x y$ for $(x,y) \in \R$. This led to the design of alternative optimizers such as Extragradient~(EG)~\citep{korpelevich1976extragradient} and Hamiltonian GD~\citep{balduzzi2018mechanics}. While these methods exhibit more favorable convergence guarantees compared to SGDA, they are relatively complex to study and some of their properties are still not well understood, especially in a stochastic setting.

In this chapter, we study Stochastic Extragradient (SEG) and Stochastic Hamiltonian Gradient Descent (SHGD). SEG performs an extra look-ahead step before evaluating the update direction,
\begin{align}\label{mm:eq:SEG_Discr_Update}
z_{k+1} = z_k - \eta F_{\gamma^1_k}(z_k - \rho F_{\gamma^2_k}(z_k)),
\end{align}
where $\rho \in \R$ is the extra stepsize. SHGD instead uses the Hamiltonian, a scalar energy associated with the size of the game vector field,
\begin{align}
    \mathcal{H}_{\gamma^1, \gamma^2}(z):= \frac{F_{\gamma^1}^{\top}(z)F_{\gamma^2}(z)}{2},
\end{align}
and follows
\begin{equation}\label{mm:eq:SHGD_Discr_Update}
    z_{k+1} = z_k - \eta \nabla \mathcal{H}_{\gamma_k^1,\gamma_k^2}(z_k).
\end{equation}
Above, $\eta \in \R^{>0}$ is the stepsize, and the mini-batches $\{ \gamma^j_k \}$ are modeled as i.i.d. random variables, uniformly distributed on $\{ 1, \cdots, N \}$, with size $B\geq 1$.

\paragraph{What this chapter does.}
The chapter follows the derive-read-test pattern established in Chapter~\ref{chap:background} and illustrated in Chapter~\ref{chap:sam}. First, we derive weak-approximation SDEs for SGDA, SEG, and SHGD, where SGDA provides the reference dynamics. For SEG, we study two regimes: in the \textit{moderate exploration} regime, i.e., $\rho=\mathcal{O}(\eta)$, the first-order SDE coincides with that of SGDA; in the \textit{aggressive exploration} regime \citep{hsieh2020explore}, i.e., $\rho=\mathcal{O}(\sqrt{\eta})$, the extra step remains visible in continuous time, and the dynamics of SEG can be interpreted as that of SGDA on an \textbf{implicitly} regularized vector field with additional \textit{implicit curvature-induced} noise; SHGD gives a complementary comparison point: its update rule fundamentally changes the dynamics \textit{explicitly} by minimizing the  Hamiltonian of the system. Therefore, SHGD uses \textbf{explicit} curvature-based information in its drift and diffusion terms.

The rest of the chapter uses this drift-diffusion decomposition to compare the algorithms. We first study the evolution of the Hamiltonian through It\^o calculus, obtaining convergence conditions that show how drift and diffusion compete. We then solve the dynamics explicitly for bilinear and generalized games. These closed-form expressions make the main trade-off visible: the extra-step parameter $\rho$ can accelerate convergence, but it can also increase asymptotic variance or even induce divergence; interestingly, in some generalized games, a negative value of $\rho$ is the natural choice. The experiments validate that the SDEs track the discrete algorithms and that the predicted speed-performance behavior appears in the original optimizers.

\section{Background on Minimax Optimization}\label{mm:sec:RelWorks}

\paragraph{Minimax optimization and vector-field methods.}
Minimax optimization is often better viewed through the associated descent-ascent vector field than through the objective value alone. In contrast to scalar minimization, the vector field need not be conservative: it may contain rotational components, and following it directly can lead to cycling or instability. This is already visible for SGDA, one of the standard stochastic methods for minimax problems, which can fail to converge even on simple landscapes~\citep{chen1997convergence,noor2003new,gidel2018variational,loizou2021stochastic}. This instability has motivated algorithms that modify the vector field before updating the parameters. Extragradient methods go back to~\citet{korpelevich1976extragradient} and use a look-ahead evaluation to stabilize the update. Hamiltonian-gradient methods instead descend a scalar energy associated with the squared norm of the game vector field~\citep{balduzzi2018mechanics,loizou2020stochastic}. This chapter focuses on SGDA, SEG, and SHGD because they represent three distinct mechanisms: following the raw stochastic vector field, modifying it implicitly through an extra step, and using curvature information explicitly through the Hamiltonian.

\paragraph{Stochastic extragradient methods.}
SEG is a prominent stochastic extension of extragradient, but its behavior depends strongly on how the two gradient evaluations are sampled and on how the extra stepsize is scaled. Independent-sample variants were studied by~\citet{nemirovski2009robust,juditsky2011solving}, while same-sample variants were analyzed by~\citet{mishchenko2020revisiting,li2022convergence}, who showed convergence of the average iterate to a neighborhood of the solution. The choice of stepsize scaling is also crucial: \citet{chavdarova2019reducing} showed divergence phenomena for same-stepsize SEG in the unconstrained monotone case, while two-scale variants and schedulers were studied by~\citet{mishchenko2020revisiting,hsieh2020explore}. Further variants were developed to reduce the cost of the extra gradient~\citep{hsieh2019convergence}, and the broad analysis of~\citet{gorbunov2022stochastic} covers several sampling and stepsize choices. The SDE analysis below complements these discrete-time results by showing how the extra step changes both the drift and the diffusion: in the $\rho=\mathcal{O}(\eta)$ regime SEG behaves like SGDA at first order, while in the $\rho=\mathcal{O}(\sqrt{\eta})$ regime it induces both vector-field regularization and curvature-dependent noise.

\begin{figure}[H]%
    \centering
    \subfloat{{\includegraphics[width=0.49\linewidth]{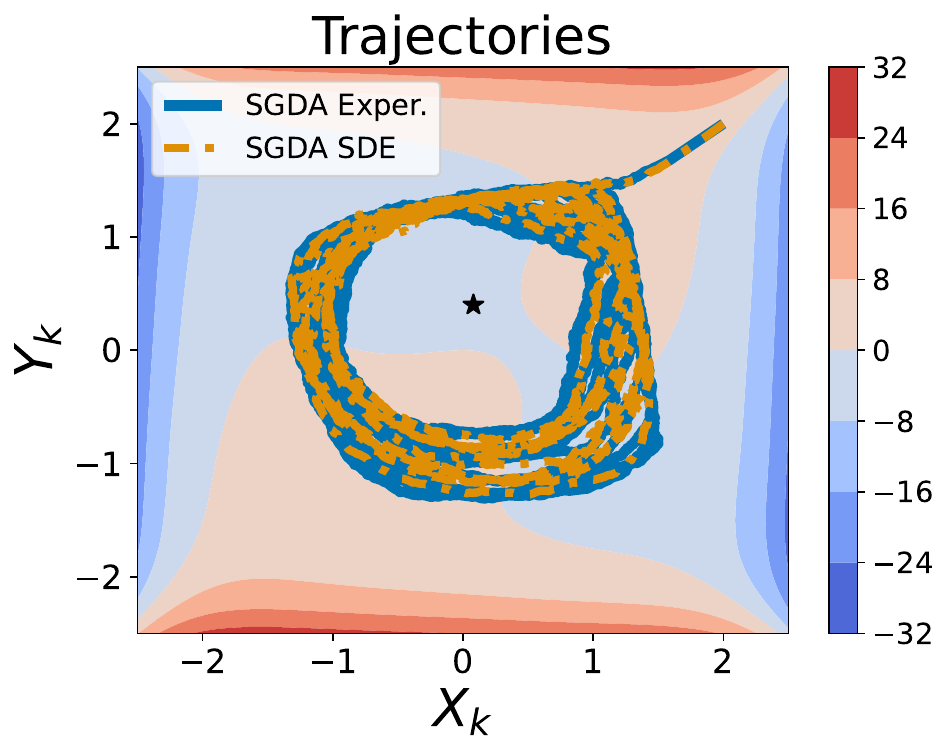} }}%
    \subfloat{{\includegraphics[width=0.49\linewidth]{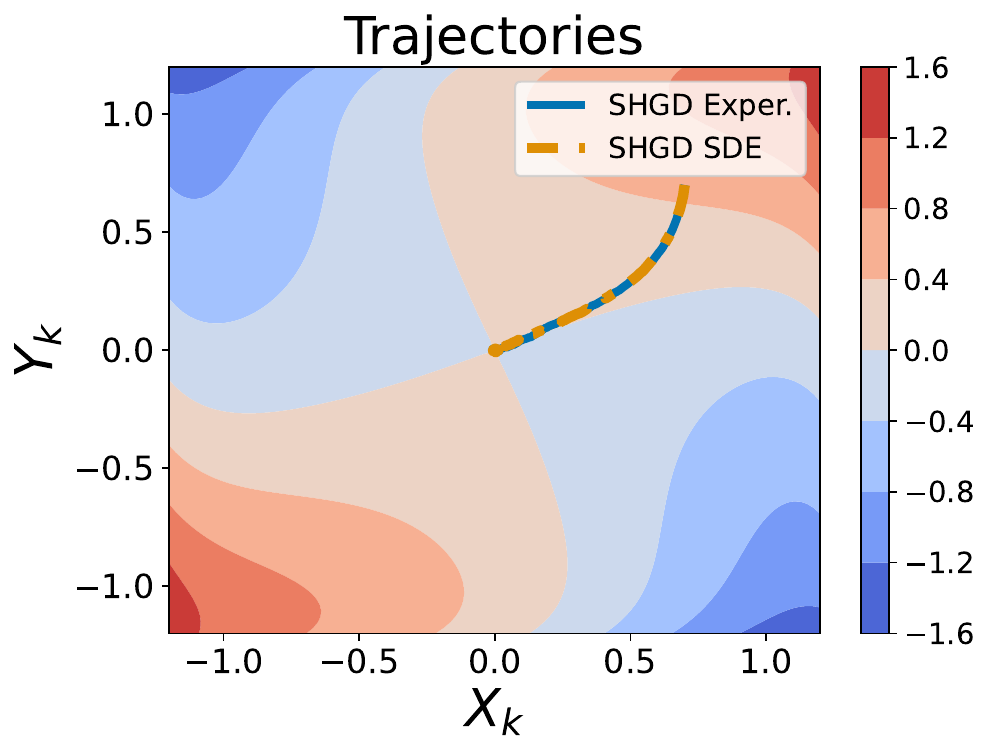} }}
    
    \subfloat{{\includegraphics[width=0.49\linewidth]{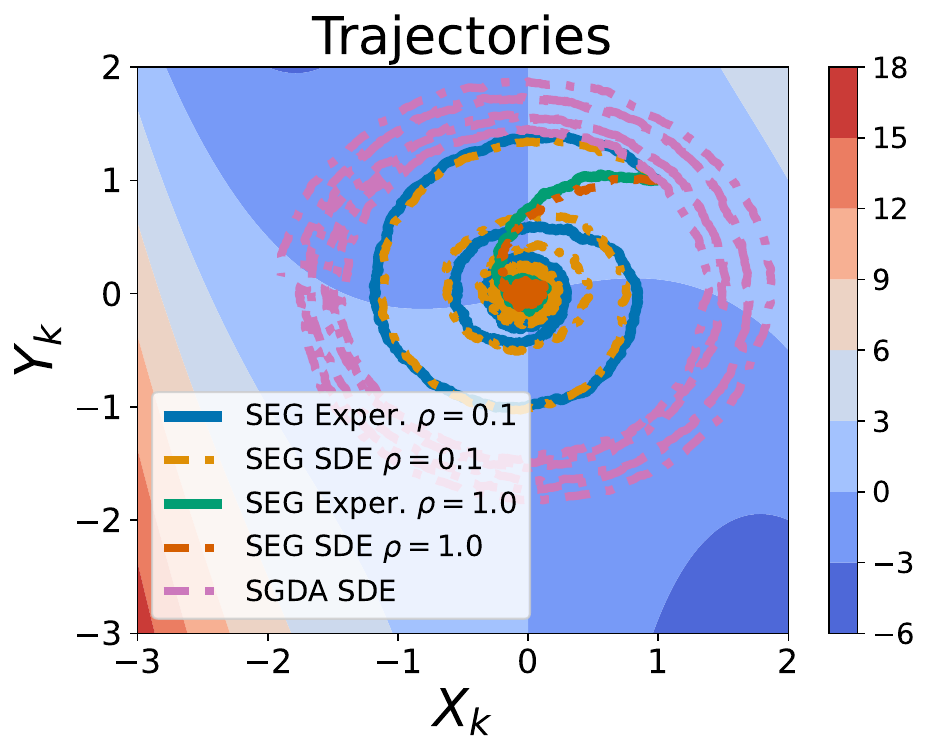} }}
    \subfloat{{\includegraphics[width=0.49\linewidth]{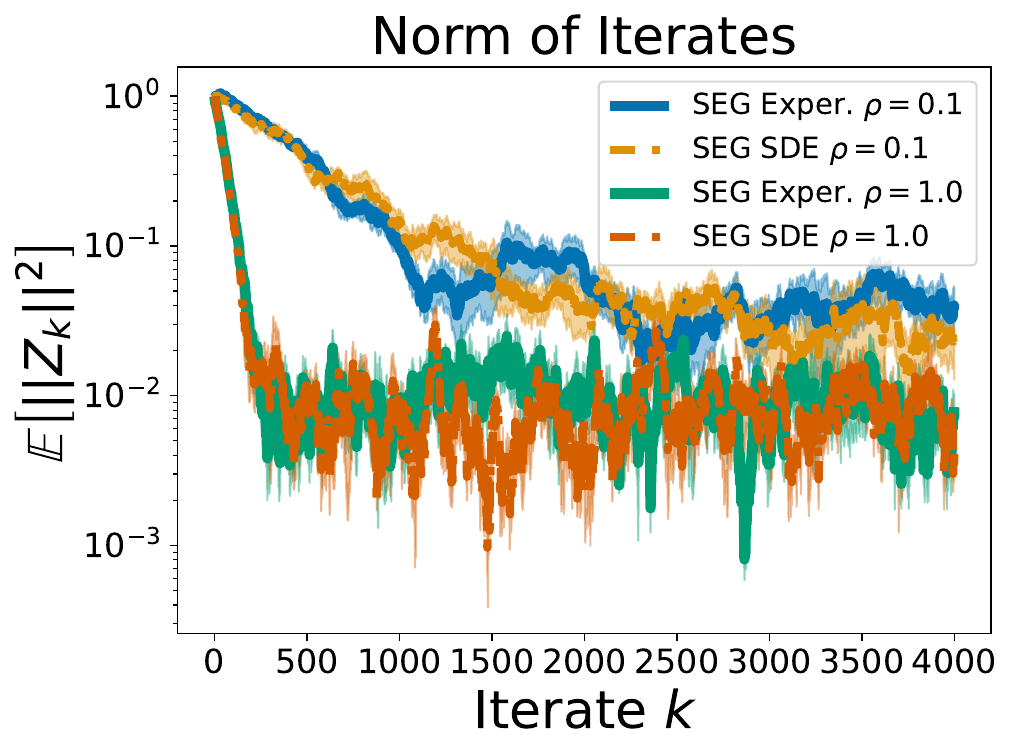} }}%
    \caption{Empirical validation of Theorem~\ref{mm:thm:SEG_SDE_Insights} and~\ref{mm:thm:SHGD_SDE_Insights}: The trajectories of the simulated SDEs match those of the respective algorithms, averaged over five runs - the SGDA trajectory gets trapped in limit cycles as well (Left); That of SHGD converges to the optimum of a highly nonlinear landscape (Center-Left); The SDE of SGDA would not be a good model for SEG (Center-Right); The SDEs and the optimizers move along the trajectory at the same speed (Right). For a description of the landscapes and of the simulation settings for the SDEs, we invite the reader to consult Appendix~\ref{mm:app:Experiments}.}%
    \label{mm:fig:SDEs}%
\end{figure}

\paragraph{Hamiltonian-gradient methods.}
A different way to control minimax dynamics is to replace the original vector field by the gradient of the Hamiltonian, i.e., an energy based on the squared norm of the field. This approach is connected to the differentiable-games perspective of~\citet{balduzzi2018mechanics} and to the stochastic Hamiltonian Gradient Descent method analyzed by~\citet{loizou2020stochastic,loizou2021stochastic}. The convergence guarantees derived in this literature are closely related to those studied in this chapter, but the SDE viewpoint exposes an additional comparison: SHGD uses curvature explicitly in the drift, and the same curvature also enters the diffusion. This makes it possible to compare SHGD with SEG not only through convergence rates, but also through their asymptotic variance and speed-performance trade-offs.

\paragraph{Continuous-time minimax dynamics.}
Several works use continuous-time models to understand minimax optimizers. \citet{ryu2019ode} derived ODEs for stochastic gradient methods with optimism and anchoring. \citet{lu2022sr} showed that several saddle-point optimizers share the same low-resolution ODE and used high-resolution ODEs to distinguish their behavior. Related HRDE analyses were developed by~\citet{chavdarova2021last}, while~\citet{hsieh2021limits} studied limits of continuous-time models for broad classes of minimax algorithms and identified possible spurious attractors. These works clarify deterministic or vanishing-noise behavior. The contribution of this chapter is to keep the finite-stepsize stochastic component visible through weak-approximation SDEs, so that drift corrections, curvature-induced diffusion, and Hamiltonian evolution can be analyzed within the same framework.

\section{Formal Statements \& Insights: The SDEs}\label{mm:sec:Insights}

We now present the SDEs for SGDA, SEG, and SHGD, which we empirically verify in Figure~\ref{mm:fig:SDEs}. All statements in this section use the weak-approximation framework introduced in Chapter~\ref{chap:background}; the complete assumptions and proofs are deferred to Appendix~\ref{app:minimax}. We start with SGDA because it is the reference dynamics against which the SEG and SHGD corrections are compared.

\subsection{SGDA SDE}
\begin{theorem}[SGDA SDE - Informal Statement of Theorem~\ref{mm:thm:SGDA_SDE}] \label{mm:thm:SGDA_SDE_Insights_Full}
Under sufficient regularity conditions, the solution of the following SDE is an order $1$ weak approximation of the discrete update of SGDA \eqref{mm:eq:SGDA_Discr_Update}:
\begin{align}\label{mm:eq:SGDA_SDE_Full_Insights}
& d Z_t = - F \left( Z_t \right) dt +\sqrt{\eta\Sigma\left( Z_t \right)}d W_{t},
\end{align}
where $\Sigma(z)$ is the noise covariance
\begin{align} \label{mm:eq:SGDA_Covar_Insights}
  \Sigma(z) = \E[\xi_{\gamma}(z)\xi_{\gamma}(z)^\top],
\end{align}
and $\xi_{\gamma}(z):= F \left(z\right) - F_{\gamma}\left(z\right)$ the noise in the sample $F_\gamma$.
\end{theorem}
This is the minimax analogue of the SGD SDE from Chapter~\ref{chap:background}: the drift is the mean vector field $-F$, while the diffusion records the covariance of the stochastic vector-field estimator. The next two subsections show how SEG and SHGD change these two objects.

\subsection{SEG SDE}
The extra-step parameter $\rho$ is the central quantity in the SDE of SEG. As in Chapter~\ref{chap:sam}, its scaling relative to $\eta$ determines whether the correction survives in the first-order continuous-time model. If $\rho=\mathcal{O}(\eta)$, the extra step is too small to affect the order-1 SDE, and SEG has the same weak approximation as SGDA, consistent with the ODE and high-resolution ODE analyses of these models~\citep{chavdarova2021last,lu2022sr}; the formal statement is Theorem~\ref{mm:thm:SEG_SDE_small_rho}. However, if the extra step $\rho$ is sizeably larger than $\eta$ \citep{hsieh2020explore}, i.e., $\rho=\mathcal{O}(\sqrt{\eta})$, SEG enters a more exploratory regime, for which the SDE becomes distinct from the first regime.

Before presenting the SDE, we introduce the notation needed to describe the correction. Let $\bgamma := (\gamma^1,\gamma^2)$, $\bar F_{\bgamma}(z) := \nabla F_{\gamma^1}(z) F_{\gamma^2}(z)$, and $\bar F(z):=\E[\bar F_{\bgamma}(z)]$. We denote the noise in $\bar F$ by $\bar \xi_{\bgamma}(z) := \bar F_{\bgamma}(z) -\bar F(z)$ and define the mixed covariance matrix $\bar \Sigma(z) = \E[\xi_{\gamma^1}(z)\bar \xi_{\bgamma}(z)^\top]$.

\begin{theorem}[Informal Statement of Theorem~\ref{mm:thm:SEG_SDE}] \label{mm:thm:SEG_SDE_Insights}
Let
\begin{align}
    & F^{\seg}(z):= F(z) - \rho \bar F(z),\\
    & \Sigma^{\seg}(z) := \Sigma(z) +\rho\left[\bar \Sigma(z) + \bar \Sigma(z)^\top\right].
\end{align}
Under sufficient regularity conditions and $\rho = \mathcal{O}(\sqrt{\eta})$, the solution of the following SDE is an order-1 weak approximation of the discrete update of SEG
\begin{align}\label{mm:eq:SEG_SDE_Full_Insights}
& d Z_t = - F^{\seg}\left( Z_t \right) dt+ \sqrt{\eta\Sigma^{\seg}\left( Z_t \right)}d W_{t}.
\end{align}
\end{theorem}

We now present Corollary~\ref{mm:thm:SEG_SDE_Simplified_Insights}, a consequence of Theorem~\ref{mm:thm:SEG_SDE_Insights} that provides a more interpretable SDE for SEG which we will use later to establish a comparison with SGDA (Eq.~\ref{mm:eq:SGDA_SDE_Full_Insights}) and SHGD (Eq.~\ref{mm:eq:SHGD_SDE_Simplified_Insights}).

\begin{corollary}[Informal Statement of Corollary~\ref{mm:thm:SEG_SDE_Simplified_SameSample}] \label{mm:thm:SEG_SDE_Simplified_Insights}
Under the assumptions of Theorem~\ref{mm:thm:SEG_SDE_Insights}, assuming $\gamma^1=\gamma^2=\gamma$, and that the stochastic gradients are $\nabla_x f_{\gamma}(z) = \nabla_x f(z) + U^x$ and $\nabla_y f_{\gamma}(z) = \nabla_y f(z) + U^y$ such that $U^x$ and $U^y$ are independent noises that do not depend on $z$, the following SDE provides an order-1 weak approximation of the discrete update of SEG
\begin{align}\label{mm:eq:SEG_SDE_Simplified_SameSample_Insights}
d Z_{t} = & -F(Z_{t})dt + \rho \nabla F(Z_{t}) F(Z_{t}) dt +   \left(\mathbf{I}_{2d} - \rho \nabla F\left( Z_{t} \right) \right) \sqrt{\eta \Sigma}  d W_t.
\end{align}
If instead $\gamma^1$ and $\gamma^2$ are uncorrelated, the SDE has a drift regularization term but no variance regularization:
\begin{align}
d Z_{t} = -F(Z_{t}) dt+ \rho \nabla F(Z_{t}) F(Z_{t}) dt + \sqrt{\eta \Sigma}  d W_t. \nonumber
\end{align}
\end{corollary}
Corollary~\ref{mm:thm:SEG_SDE_Simplified_Insights} makes the comparison with SGDA explicit. The drift acquires the stabilizing correction $\rho\nabla F F$, while the diffusion is modified by the factor $\mathbf{I}_{2d}-\rho\nabla F$ when the same sample is used in the extra step and the update step. Thus, SEG changes not only the average vector field, but also the geometry of the stochastic noise.

\subsection{SHGD SDE}
\begin{theorem}[SHGD SDE - Informal Statement of Theorem~\ref{mm:thm:SHGD_SDE}] \label{mm:thm:SHGD_SDE_Insights}
Let $\mathcal{H}_\bgamma := \mathcal{H}_{\gamma^1,\gamma^2}$ and let us define
\begin{align}
    &F^{\shgd}(z):=\nabla \E \left[ \mathcal{H}_{\bgamma} \left( z \right)  \right],\\
    &\Sigma^{\shgd}(z):=\E \left[ \hat \xi_\bgamma(z)\hat \xi_\bgamma(z)^\top\right],
\end{align}
where $\hat \xi_\bgamma(z) = F^{\shgd}(z) - \nabla \mathcal{H}_{\bgamma} \left( z \right)$. Under sufficient regularity conditions, the solution of the following SDE is the order-1 weak approximation of the discrete update of SHGD \eqref{mm:eq:SHGD_Discr_Update}:
\begin{align}\label{mm:eq:SHGD_SDE_Full_Insights}
d Z_t = - F^{\shgd} \left( Z_t \right) dt +\sqrt{\eta\Sigma^{\shgd}\left( Z_t \right)}d W_{t}.
\end{align}
\end{theorem}

\newpage

As for SEG, the following simplified form is useful for interpretation:
\begin{corollary}[Informal Statement of Corollary~\ref{mm:thm:SHGD_SDE_Simplified_SameSample}] \label{mm:thm:SHGD_SDE_Simplified_Insights}
Under the assumptions of Theorem~\ref{mm:thm:SHGD_SDE_Insights}, assuming $\gamma^1=\gamma^2=\gamma$, and that the stochastic gradients are $\nabla_x f_{\gamma}(z) = \nabla_x f(z) + U^x$ and $\nabla_y f_{\gamma}(z) = \nabla_y f(z) + U^y$ such that $U^x$ and $U^y$ are independent noises that do not depend on $z$, the SDE is
\begin{align}\label{mm:eq:SHGD_SDE_Simplified_Insights}
    d Z_t & = - \nabla \mathcal{H} \left( Z_t \right) dt + \sqrt{\eta} \nabla^2 f \left( Z_t \right) \sqrt{\Sigma} d W_{t}.
\end{align}
If instead $\gamma^1$ and $\gamma^2$ are uncorrelated, the SDE is the same but with less variance:
\begin{equation}
    d Z_t = - \nabla \mathcal{H} \left( Z_t \right) dt + \sqrt{\frac{\eta}{2}} \nabla^2 f \left( Z_t \right) \sqrt{\Sigma} d W_{t}.
\end{equation}
\end{corollary}
\paragraph{Empirical Validation.} Figure~\ref{mm:fig:SDEs} shows the empirical validation of Theorem~\ref{mm:thm:SEG_SDE_Insights} and Theorem~\ref{mm:thm:SHGD_SDE_Insights}: The leftmost panel shows that the SDE of SGDA matches the algorithm and is also attracted to a limit cycle. The center-left panel shows that the SDE of SHGD matches the empirical optimization of a highly nonlinear landscape. The center-right panel shows that the SDE of SEG matches its discrete-time counterpart for different values of $\rho$ and clearly shows that the SDE of SGDA is not a good model to describe the dynamics of SEG. The rightmost panel shows the evolution of the norm of the iterates in time: we understand that SDE $Z_{k\eta}$ and optimizer iterate $z_k$ move at the same speed along the trajectory. This justifies their use as investigation tools.

\subsection{Comparisons}
\label{mm:subsec:Interpretation}
\begin{figure}[H]%
    \centering
    \subfloat{{\includegraphics[width=0.49\linewidth]{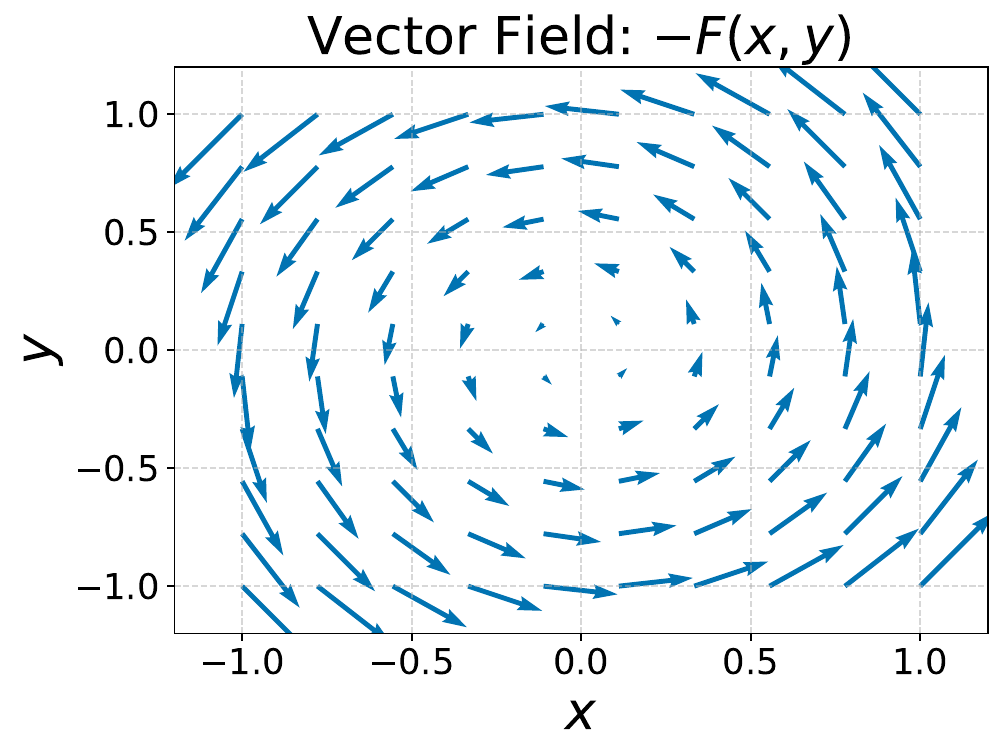} }}%
    \subfloat{{\includegraphics[width=0.49\linewidth]{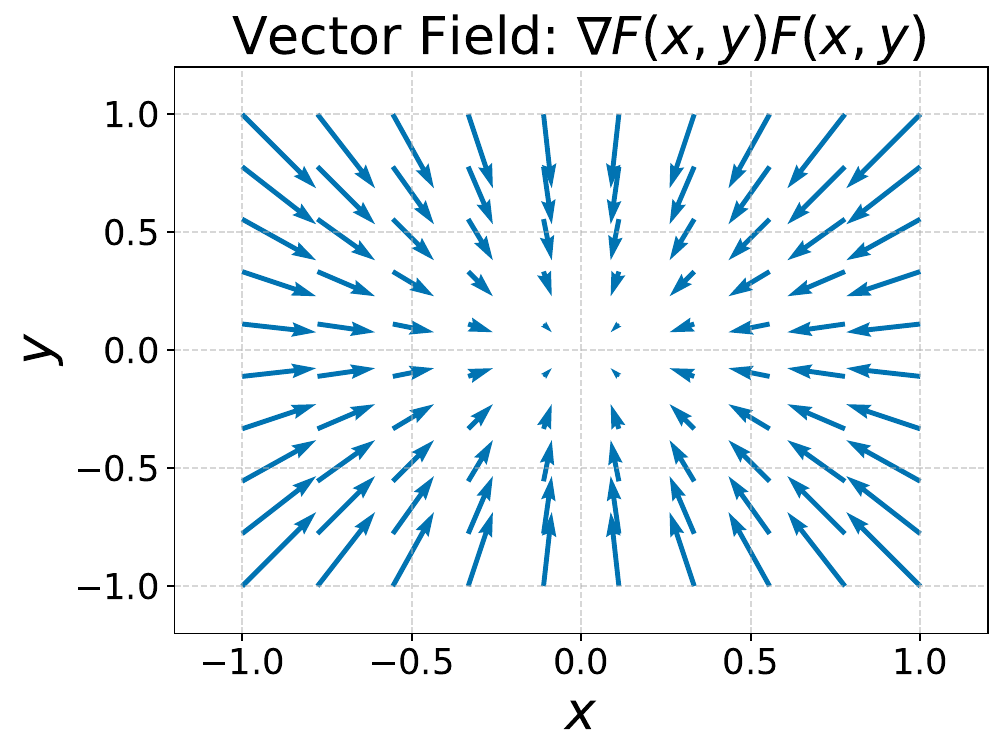} }} \\
    
    \subfloat{{\includegraphics[width=0.49\linewidth]{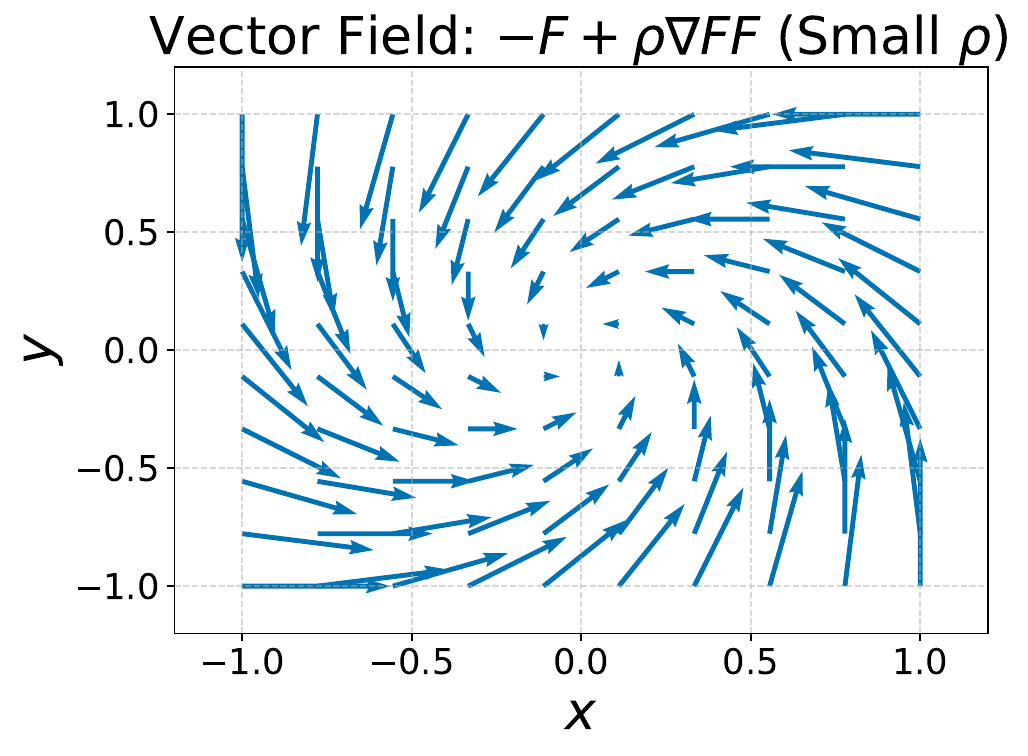} }}%
    \subfloat{{\includegraphics[width=0.49\linewidth]{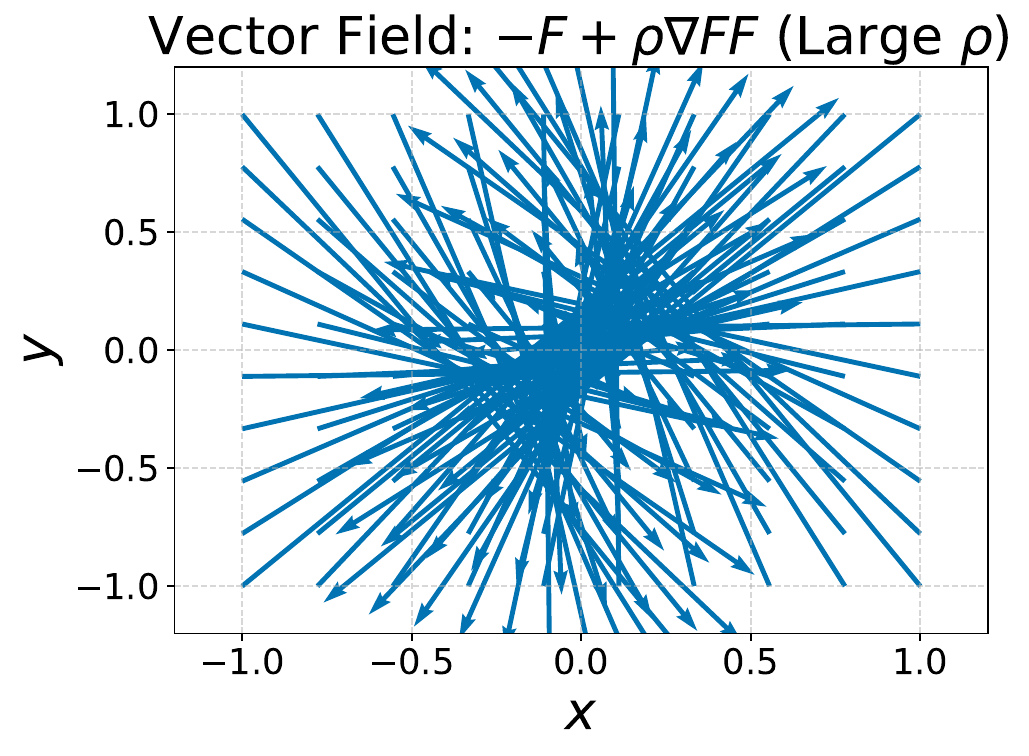} }}%
    \caption{Graphical representation of the \textit{implicit regularization} of the vector field of SEG for $f(x,y) = x y$: $-F$ spins the dynamics in a circle (Left); $+ \nabla F F$ pulls it towards $0$ (Center-Left); If $\rho$ is small, $-F + \rho \nabla F F$ combines the two fields and spirals towards the origin (Center-Right); If $\rho$ is large, $-F + \rho \nabla F F$ is a chaotic field that makes the dynamics diverge (Right).}%
    \label{mm:fig:VectorFields}%
\end{figure}

The three SDEs clarify how the algorithms differ at the drift-diffusion level.
\begin{enumerate}
    \item SGDA follows the raw descent-ascent field $F=\Tilde{\nabla} f$, where $\Tilde{\nabla}:= \left(\nabla_x, -\nabla_y\right)$. By contrast, SEG \textit{implicitly} changes the drift:
    \begin{equation*}
    F^{\seg}= \Tilde{\nabla} \left[f+ \frac{\rho}{2} \left[\lVert \nabla_y f  \rVert_2^2- \lVert \nabla_x f  \rVert_2^2 \right]\right].
    \end{equation*}
    Therefore, the dynamics of SEG is equivalent to that of SGDA on an \textbf{implicitly} regularized vector field. Figure~\ref{mm:fig:VectorFields} illustrates this phenomenon.
    \item The presence of $\rho \nabla F$ in the diffusion term of SEG shows that the extra step \textbf{implicitly} adds (on top of that of SGDA) a noise component that depends on the curvature of the landscape.
    \item SHGD is a second-order method that \textbf{explicitly} optimizes the Hamiltonian, which by definition uses curvature-based information. Our SDE shows how this results in $\nabla^2 f$ directly affecting its noise structure.
\end{enumerate}
This is the minimax analogue of the mechanism in Chapter~\ref{chap:sam}: the optimizer changes both the effective deterministic force and the way noise is shaped by curvature. The next sections use these SDEs to study convergence and the speed-performance trade-off.

\section{Convergence Conditions}\label{mm:sec:ConvConditions}
We now use the SDEs to study the evolution of the Hamiltonian. This is the natural observable for comparing minimax methods: it measures the size of the vector field and is the quantity explicitly optimized by SHGD. Applying It\^o's lemma separates a stabilizing drift contribution from a destabilizing diffusion contribution. The resulting bounds show when the stochastic dynamics decay to zero, when they converge only to a noise floor, and how stepsize schedules can recover convergence.
\subsection{SHGD}
We begin by introducing an auxiliary result that elucidates the evolution of the Hamiltonian. Here we denote by $Z_t$ the stochastic process that defines the evolution of SHGD. We also define $H_t = \E_\bgamma[\mathcal{H}_{\bgamma}(Z_t)]$ and $\Sigma^{\shgd}_t:= \Sigma^{\shgd}(Z_t)$. Then,
$$\E\left[\dot H_t\right] = - \E\left[\|\nabla H_t\|^2\right] + \frac{\eta}{2} \tr\left(\E\left[\Sigma^{\shgd}_t\nabla^2 H_t\right]\right).$$

\newpage

We observe that
\begin{enumerate}
    \item $- \E \left[\|\nabla H_t\|^2\right]$ comes from the drift of the SDE and pulls the dynamics towards regions with zero energy.
    \item $\frac{\eta}{2} \tr\left(\E\left[\Sigma^{\shgd}_t\nabla^2 H_t\right]\right)$ is induced by the diffusion term and has an adversarial effect.
    \item Convergence can only be achieved if the pulling force is stronger than the repulsive one, even at vanishing energies.
\end{enumerate}
We formalize this in Theorem~\ref{mm:theorem:SHGD_GenConv_Insights} and Corollary~\ref{mm:cor:SHGD_Conv_Insights}.

\begin{theorem}[SHGD General Convergence] \label{mm:theorem:SHGD_GenConv_Insights}
Consider the solution $Z_t$ of the SHGD SDE with $\gamma^1\ne\gamma^2$.
Let $v_t := \E \left[\E_{\bgamma}  \left[ \lVert \nabla \mathcal{H}_t \left( Z_t \right) -  \nabla \mathcal{H}_{\bgamma} \left( Z_t \right) \rVert_2^2 \right]\right]$ measure the error in $ \nabla \mathcal{H}$, in expectation over the whole randomness up to time $t$. Suppose that:

\vspace{0.1cm}

\begin{enumerate}
    \item The smallest eigenvalue (in absolute value) $\mu$ of $\nabla^2 f(z)$ is non-zero;
    \item $\tr \left(\nabla^2 H(z) \right) < \mathcal{L}_{\mathcal{T}}$, for all $z\in\R^{2d}$.
\end{enumerate}

\vspace{0.1cm}

Then,

\vspace{0.1cm}

\begin{equation}
    \E \left[ H_t \right] \leq  e^{-2\mu^2t} \left[ H_0 + \frac{\eta\mathcal{L}_{\mathcal{T}}}{2} \int_0^t v_s  e^{2\mu^2 s} ds \right].
\end{equation}
\end{theorem}

\begin{corollary} \label{mm:cor:SHGD_Conv_Insights}
Under the assumptions of Theorem~\ref{mm:theorem:SHGD_GenConv_Insights}, if for $\mathcal{L}_{\mathcal{V}}>0$

\vspace{0.1cm}

\begin{equation}\label{mm:eq:Scaling_Vt}
    v_t \leq \mathcal{L}_{\mathcal{V}} \E \left[ H_t \right],
\end{equation}

\vspace{0.1cm}

the solution is more explicit:

\vspace{0.1cm}

\begin{equation}
    \E \left[H_t \right] \leq  H_0  e^{\left(-2 \mu^2 + \eta \mathcal{L}_{\mathcal{V}} \mathcal{L}_{\mathcal{T}} \right)t}.
\end{equation}

\vspace{0.1cm}

If instead

\vspace{0.1cm}

\begin{equation}\label{mm:eq:Bounded_Vt}
    v_t \leq \mathcal{L}_{\mathcal{V}},
\end{equation}
we have

\vspace{0.1cm}

\begin{equation}
    \E \left[ H_t \right] \leq H_0 e^{-2 \mu^2 t} + \left( 1 - e^{-2 \mu^2 t}  \right) \frac{\eta \mathcal{L}_{\mathcal{V}} \mathcal{L}_{\mathcal{T}}}{2 \mu^2}.
\end{equation}
\end{corollary}

\vspace{0.1cm}

\paragraph{Discussion about Assumptions.} The assumptions above are used as convenient sufficient conditions for turning the Hamiltonian identity into explicit bounds and are not restrictive. Independent mini-batches are standard in the SHGD analysis of \citet{loizou2020stochastic}. The two alternatives above correspond to two noise regimes. Lipschitz continuity of $\nabla \mathcal{H}_{\gamma^1,\gamma^2}$ together with Error Bound on $F$ implies Eq.~\ref{mm:eq:Scaling_Vt}, while bounded variance of $\nabla \mathcal{H}_{\gamma^1,\gamma^2}$ implies Eq.~\ref{mm:eq:Bounded_Vt}.

\paragraph{Bilinear examples.} In the following, we analyze bilinear games where we can provide explicit formulas for the results presented above. We consider $f(x,y) = x^{\top} \E_{\xi} \left[ \mathbf{\Lambda}_{\xi} \right] y$ and $f(x,y) = x^{\top} \mathbf{\Lambda} y$, where $\mathbf{\Lambda}$ and $\mathbf{\Lambda}_{\xi}$ are square, diagonal, and positive semidefinite matrices.

\begin{theorem}\label{mm:thm:SHGD_Convergence_PIBG_NoM_Insights}
For $f(x,y) = x^{\top} \E_{\xi} \left[ \mathbf{\Lambda}_{\xi} \right] y$, Eq.~\ref{mm:eq:Scaling_Vt} holds and we have
\begin{equation}
    \frac{\E \left[\lVert Z_t \rVert^2 \right]}{2} = \sum_{i=1}^{d} \frac{\lVert Z^i_0 \rVert^2}{2} e^{- \left(2 \lambda^2_i - \eta \sigma_i^2 \left(2 \lambda_i^2 + \sigma_i^2\right) \right) t}.
\end{equation}
In particular, $\frac{\E \left[\lVert Z_t \rVert^2 \right]}{2} \overset{t \rightarrow \infty}{=} 0 $ if $\eta < \frac{2 \lambda^2_i}{\sigma_i^2 \left(2 \lambda_1^2 + \sigma_i^2\right)}, \quad \forall i$.
\end{theorem}
In this case, the noise structure is such that $v_t$ scales like $\E \left[ H_t \right]$. Thus, $\E \left[ H_t\right]$ exponentially decays to $0$.

\begin{theorem}\label{mm:thm:SHGD_Convergence_PIBG_NoG_Insights_NoSched}
For $f(x,y) = x^{\top}\mathbf{\Lambda} y$ and covariance noise $\Sigma:= \diag(\sigma_1, \cdots, \sigma_d)$,  Eq.~\ref{mm:eq:Bounded_Vt} holds and
\begin{equation}
     \frac{\E \left[\lVert Z_t \rVert^2 \right]}{2} = \sum_{i=1}^{d}  \frac{\lVert Z^i_0 \rVert^2}{2} e^{-2 \lambda^2_i t} + \frac{\eta \sigma_i^2}{2}  \left( 1- e^{-2 \lambda^2_i t} \right),
\end{equation}
which implies that $\frac{\E \left[\lVert Z_t \rVert^2 \right]}{2} \overset{t \rightarrow \infty}{=} \frac{\eta}{2} \sum_{i=1}^{d} \sigma_i^2 >0$.
\end{theorem}
In this case, $v_t$ is bounded, meaning that $\E \left[ H_t\right]$ exponentially reaches a level of suboptimality.

Now we provide a sufficient condition to craft stepsize schedulers that recover convergence.
\begin{theorem}\label{mm:thm:SHGD_Convergence_PIBG_NoG_Insights_Sched}
Under the assumptions of Theorem~\ref{mm:thm:SHGD_Convergence_PIBG_NoG_Insights_NoSched}, for any stepsize scheduler $\eta_t$, $\frac{\E \left[\lVert Z_t \rVert^2 \right]}{2}$ is equal to
\begin{equation*}
     \sum_{i=1}^{d} e^{-2 \lambda^2_i \int_0^t \eta_s ds} \left(\frac{\lVert Z^i_0 \rVert^2}{2} + \eta \sigma_i^2 \lambda_i^2 \int_0^t e^{2 \lambda^2_i \int_0^s\eta_r dr} \eta^2_s ds\right).
\end{equation*}
Among other possible choices of $\eta_t$,
\begin{equation*}
    \eta_t = \frac{1}{(t+1)^{\gamma}} \implies \frac{\E \left[\lVert Z_t \rVert^2 \right]}{2} \rightarrow 0,  \text{ for }\gamma \in \{0.5, 1\}.
\end{equation*}
\end{theorem}

\subsection{SEG}
Let $Z_t$ be the solution of the SEG SDE. Define $H_t = \E_\bgamma[\mathcal{H}_{\bgamma}(Z_t)]$, $\Sigma^{\seg}_t:= \Sigma^{\seg}(Z_t)$, and $F^{\seg}_t:=F^{\seg}(Z_t)$. Then,
$$\E\left[\dot H_t\right] = - \E\left[\nabla H_t^{\top} F^{\seg}_t\right] + \frac{\eta}{2} \tr\left(\E\left[\Sigma^{\seg}_t\nabla^2 H_t\right]\right).$$
Once again, we have to study how the pulling and repulsive forces balance each other in order to dissect the convergence behavior of SEG.

\newpage

\begin{theorem}[SEG General Convergence] \label{mm:theorem:SEG_GenConv_Insights}Consider the solution $Z_t$ of the SEG SDE with $\gamma^1\ne\gamma^2$.
Let $v_t := \E \left[\E_{\bgamma}  \left[\lVert  F^{\seg}\left( Z_t \right) - F^{\seg}_{\bgamma}\left( Z_t \right) \rVert_2^2 \right]\right]$ measure the error in $ F^{\seg}$, in expectation over the whole randomness up to time $t$. Suppose that:
\begin{enumerate}
    \item The smallest eigenvalue (in absolute value) $\mu_{\rho}$ of $\mathbf{M}$ is non-zero, where $\mathbf{M} = \diag(\mathbf{M}_{1,1},\mathbf{M}_{2,2})$, with $\mathbf{M}_{1,1}:=  \nabla^2 f_{xx}+\rho \left( \nabla^2 f_{xy} \nabla^2 f_{xy}^T  - \nabla^2 f_{xx}^2  \right)$, and $\mathbf{M}_{2,2}:= -\nabla^2 f_{yy}+\rho \left( \nabla^2 f_{xy} \nabla^2 f_{xy}^T  - \nabla^2 f_{yy}^2  \right)$;
    \item $\tr \left(\nabla^2 H (z)\right) < \mathcal{L}_{\mathcal{T}}$, for all $z\in\R^{2d}$.
\end{enumerate}
Then,
\begin{equation}
    \E \left[ H_t \right] \leq  e^{-2\mu_{\rho}^2t} \left[ H_0 + \frac{\eta\mathcal{L}_{\mathcal{T}}}{2} \int_0^t v_s  e^{2\mu_{\rho}^2 s} ds \right].
\end{equation}
\end{theorem}
\begin{corollary}\label{mm:cor:SEG_Conv_Insights}
   The very same result as Corollary~\ref{mm:cor:SHGD_Conv_Insights} holds where we substitute $\mu$ with $\mu_{\rho}$.
\end{corollary}

\paragraph{Discussion about Assumptions.} Independent mini-batches are used in independent-sample SEG~\citep{du2022optimal,gorbunov2022stochastic}, and are not a necessary condition. The two conditions on $v_t$ mirror the SHGD case: $\kappa_1$-Lipschitz continuity on $F_{\gamma^1}$, $\kappa_2$-Lipschitz continuity on $\nabla F_{\gamma^1} F_{\gamma^2}$, and $\beta$-Error Bound on $F$, imply $v_t \leq \beta^2 (\kappa_1^2 + \rho^2 \kappa_2^2) \E \left[ H_t \right]$; $\sigma_1$-Bounded variance on $F_{\gamma^1}$ and $\sigma_2$-Bounded variance on $\nabla F_{\gamma^1} F_{\gamma^2}$, imply $v_t \leq \sigma_1^2 + \rho^2 \sigma_2^2$. 

Interestingly, the dependence on $\rho$ already indicates the trade-off: increasing $\rho$ can strengthen the stabilizing drift, but it can also increase the stochastic error and lead to divergence.

\paragraph{Bilinear examples.}
\begin{theorem} \label{mm:thm:SEG_Convergence_PIBG_NoM_Insights}
For $f(x,y) = x^{\top} \E_{\xi} \left[ \mathbf{\Lambda}_{\xi} \right] y$, we have
\begin{equation}\label{mm:eq:SEG_StochPIBG_ExpDecay}
    \frac{\E \left[\lVert Z_t \rVert^2 \right]}{2} = \sum_{i=1}^{d} \frac{\lVert Z^i_0 \rVert^2}{2} e^{- \left(2 \rho \lambda^2_i - \eta \sigma_i^2 \left( 1 + \rho^2\left(2 \lambda_i^2 + \sigma_i^2\right)\right) \right) t}.
\end{equation}

In particular, $\frac{\E \left[\lVert Z_t \rVert^2 \right]}{2} \overset{t \rightarrow \infty}{=} 0 $ if, for all $i \in \{1, \cdots, d\}$,
\begin{equation} \label{mm:eq:ConvConditionSEG}
    2 \rho \lambda^2_i - \eta \sigma_i^2 \left( 1 + \rho^2\left(2 \lambda_i^2 + \sigma_i^2\right)\right)>0.
\end{equation}
\end{theorem}

\begin{theorem}\label{mm:thm:SEG_Convergence_PIBG_NoG_Insights_NoSched}
For $f(x,y) = x^{\top} \mathbf{\Lambda} y$ and covariance noise $\Sigma:= \diag(\sigma_1, \cdots, \sigma_d)$, $\frac{\E \left[\lVert Z_t \rVert^2 \right]}{2}$ is equal to
\begin{equation}\label{mm:eq:SEG_PIBG_ExpDecay}
     \sum_{i=1}^{d}  \frac{\lVert Z^i_0 \rVert^2}{2} e^{-2\rho \lambda^2_i t} + \frac{\eta \sigma_i^2}{2} \frac{1 + \rho^2 \lambda_i^2}{\rho \lambda_i^2} \left( 1- e^{-2 \rho\lambda^2_i t} \right),
\end{equation}
which implies that
\begin{equation}\label{mm:eq:SuboptSEG}
    \frac{\E \left[\lVert Z_t \rVert^2 \right]}{2} \overset{t \rightarrow \infty}{=} \frac{\eta}{2} \sum_{i=1}^{d} \sigma_i^2 \frac{1 + \rho^2 \lambda_i^2}{\rho \lambda_i^2}>0.
\end{equation}
\end{theorem}
As for SHGD, decreasing stepsizes can remove the noise floor.

\begin{figure}%
    \centering
    \subfloat{{\includegraphics[width=0.49\linewidth]{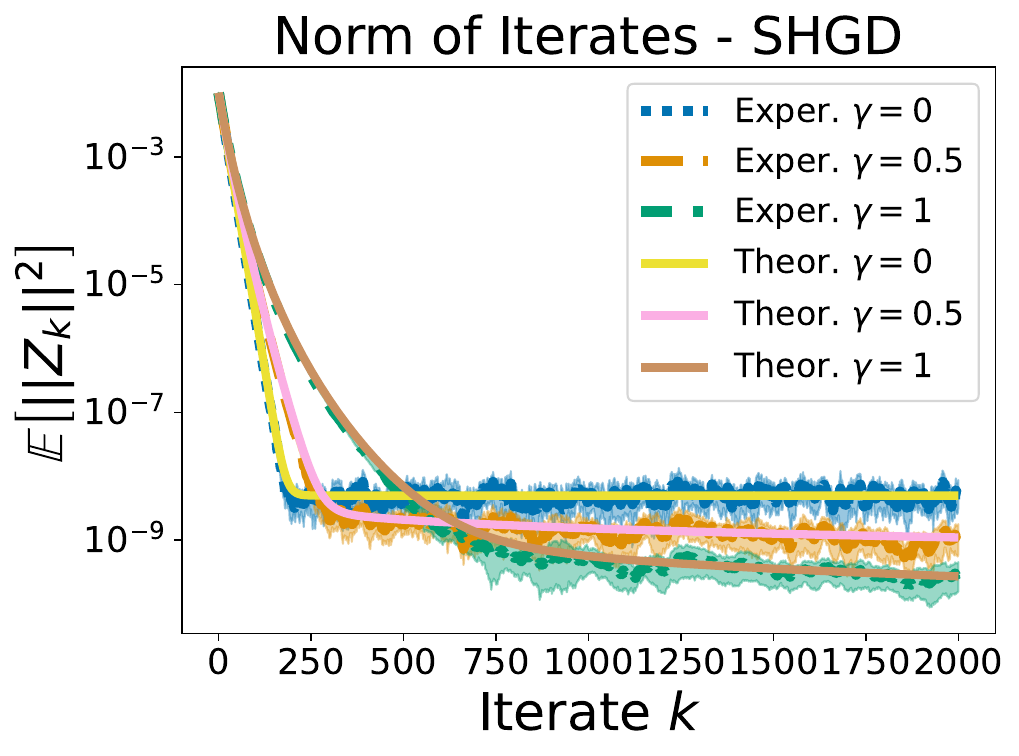} }}%
    \subfloat{{\includegraphics[width=0.49\linewidth]{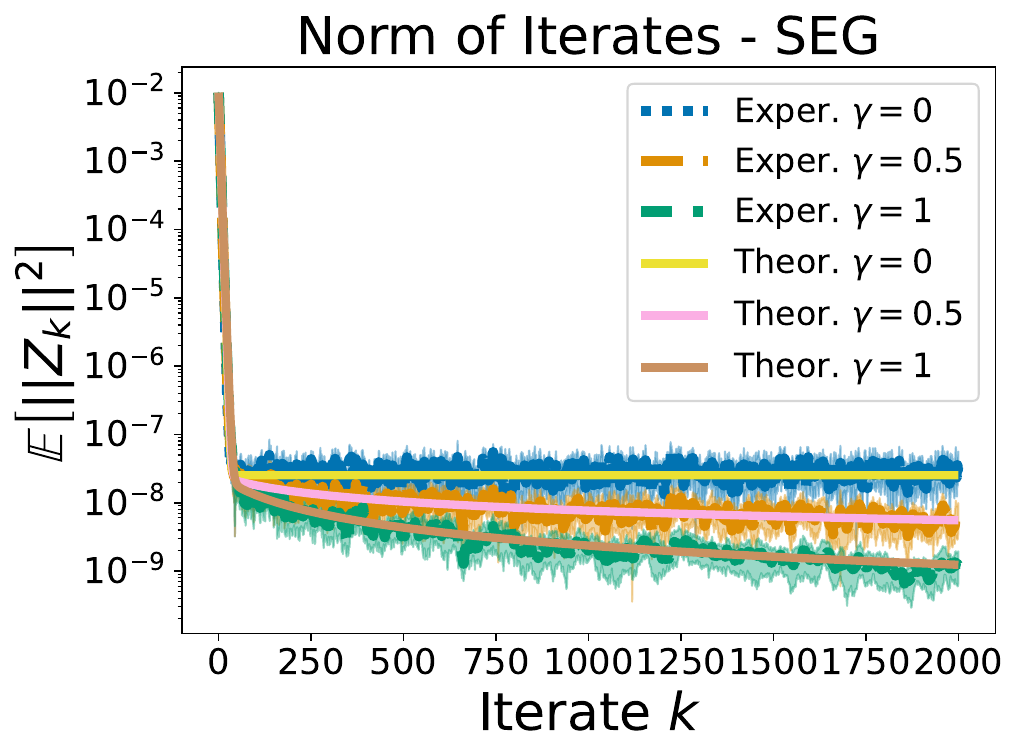} }}
    \caption{Empirical validation of Theorem~\ref{mm:thm:SHGD_Convergence_PIBG_NoG_Insights_NoSched} and Theorem~\ref{mm:thm:SHGD_Convergence_PIBG_NoG_Insights_Sched} (Left); Theorem~\ref{mm:thm:SEG_Convergence_PIBG_NoG_Insights_NoSched} and Theorem~\ref{mm:thm:SEG_Convergence_PIBG_NoG_Insights_Sched} (Right): The dynamics of $\E \left[\lVert Z_t \rVert^2 \right]$ averaged across $5$ runs closely matches that prescribed by our results for all schedulers. Both for SEG and SHGD, $\eta=0.01$, while $\rho=1$.}%
    \label{mm:fig:Schedulers}%
\end{figure}

\begin{theorem} \label{mm:thm:SEG_Convergence_PIBG_NoG_Insights_Sched}
Under the assumptions of Theorem~\ref{mm:thm:SEG_Convergence_PIBG_NoG_Insights_NoSched}, for any stepsize scheduler $\eta_t$, $\frac{\E \left[\lVert Z_t \rVert^2 \right]}{2}$ is equal to
\begin{align}
     & \sum_{i=1}^{d} e^{-2 \lambda^2_i \rho \int_0^t \eta_s ds} \left(\frac{\lVert Z^i_0 \rVert^2}{2} + \eta \sigma_i^2  \int_0^t e^{2 \lambda^2_i \rho\int_0^s\eta_r dr} \eta^2_s (1 + \lambda_i^2 \rho^2) ds\right).
\end{align}
In particular, consistently with \citep{hsieh2020explore},
\begin{equation*}
    \eta_t = \frac{1}{(t+1)^{\gamma}} \implies \frac{\E \left[\lVert Z_t \rVert^2 \right]}{2} \rightarrow 0,  \text{ for }\gamma \in \{0.5, 1\}.
\end{equation*}
\end{theorem}
The left panel of Figure~\ref{mm:fig:Schedulers} shows the empirical validation of Theorem~\ref{mm:thm:SHGD_Convergence_PIBG_NoG_Insights_NoSched} and Theorem~\ref{mm:thm:SHGD_Convergence_PIBG_NoG_Insights_Sched}; the right panel shows that of Theorem~\ref{mm:thm:SEG_Convergence_PIBG_NoG_Insights_NoSched} and Theorem~\ref{mm:thm:SEG_Convergence_PIBG_NoG_Insights_Sched}. The left panel of Figure~\ref{mm:fig:VarianceAndNoM} in the appendix shows the same for Theorem~\ref{mm:thm:SHGD_Convergence_PIBG_NoM_Insights} and Theorem~\ref{mm:thm:SEG_Convergence_PIBG_NoM_Insights}. Additional details are provided in Appendix~\ref{mm:app:Experiments}.

\paragraph{Takeaway.} \begin{enumerate}
    \item If the uncertainty $v_t$ is well behaved like in Theorem~\ref{mm:thm:SHGD_Convergence_PIBG_NoM_Insights} and Theorem~\ref{mm:thm:SEG_Convergence_PIBG_NoM_Insights}, the Hamiltonian decays exponentially to $0$;
    \item When $v_t$ is constant as in Theorem~\ref{mm:thm:SHGD_Convergence_PIBG_NoG_Insights_NoSched} and Theorem~\ref{mm:thm:SEG_Convergence_PIBG_NoG_Insights_NoSched}, both algorithms exponentially reach a level of suboptimality that depends on the curvature of the landscape (and on $\rho$ for SEG);
    \item Theorem~\ref{mm:thm:SHGD_Convergence_PIBG_NoG_Insights_Sched} and Theorem~\ref{mm:thm:SEG_Convergence_PIBG_NoG_Insights_Sched} provide a recipe to craft schedulers that recover convergence. We provide an example of such sufficient conditions;
    \item Eq.~\ref{mm:eq:SEG_StochPIBG_ExpDecay} and \eqref{mm:eq:SEG_PIBG_ExpDecay} clearly show that large $\rho$ speeds up the convergence. However, this might violate Eq.~\ref{mm:eq:ConvConditionSEG} and increase the suboptimality in Eq.~\ref{mm:eq:SuboptSEG}.
\end{enumerate}

\section{Generalized Games: Exact Expression for the Dynamics} \label{mm:sec:Inter2}

The previous section used the Hamiltonian to obtain convergence bounds. We now make the SEG-SHGD comparison more explicit by solving the SDEs on generalized games of the form
\[
    f(x,y) = \frac{x^{\top} \mathbf{A} x}{2} + x^{\top} \mathbf{\Lambda} y - \frac{y^{\top} \mathbf{A} y}{2},
\]
where $\mathbf{\Lambda}$ and $\mathbf{A}$ are square, diagonal, and positive semidefinite matrices. The bilinear case is recovered by taking $\mathbf{A}=\mathbf{0}$. These landscapes are simple enough to solve exactly, but rich enough to show how curvature changes both convergence speed and asymptotic variance.

\subsection{Exact Dynamics - SEG}

\begin{theorem}[Exact Dynamics of SEG] \label{mm:thm:SEG_Dynamic_Insights_FBG}
Under the assumptions of Corollary~\ref{mm:thm:SEG_SDE_Simplified_Insights}, we take the covariance of the gradient noise to be $\sigma \mathbf{I}_d$, which gives that
    \begin{equation}
    Z_t = \mathbf{\mathbf{\Tilde{E}}}(t) \mathbf{\mathbf{\Tilde{R}}}(t) \left( z + \sqrt{\eta} \sigma \int_{0}^t \mathbf{\mathbf{\Tilde{E}}}(-s) \mathbf{\mathbf{\Tilde{R}}}(-s)  \mathbf{M} d W_s\right),
\end{equation}
    $\mathbf{\mathbf{\Tilde{E}}}(t)= \left[\begin{array}{ll} \mathbf{E}(t) & \mathbf{0}_d  \\  \mathbf{0}_d  & \mathbf{E}(t) \end{array}\right],\mathbf{\mathbf{\Tilde{R}}}(t)=\left[\begin{array}{ll} \mathbf{C}(t) & -\mathbf{S}(t)  \\  \mathbf{S}(t)  & \mathbf{C}(t) \end{array}\right]$, and $\mathbf{M}=\left[\begin{array}{ll} \mathbf{I}_d - \rho \mathbf{A} & - \rho \mathbf{\Lambda}  \\ \rho \mathbf{\Lambda}  & \mathbf{I}_d - \rho \mathbf{A}  \end{array}\right] $,
where
\begin{equation}\label{mm:eq:SEGExpMatrix}
    \mathbf{E}(t):=\diag{\left( e^{\rho \left(a_{1}^{2} - \lambda_1^2\right)t - a_1 t}, \cdots, e^{\rho \left(a_{d}^{2} - \lambda_d^2\right)t - a_d t} \right)},
\end{equation}
\begin{equation}
    \mathbf{C}(t):= \diag{\left( \cos{(\hat{\lambda}_1 t)}, \cdots, \cos{(\hat{\lambda}_d t)}\right)},
\end{equation} 
\begin{equation}
    \mathbf{S}(t):= \diag{\left( \sin{(\hat{\lambda}_1 t)}, \cdots, \sin{(\hat{\lambda}_d t)}\right)},
\end{equation}
and $\hat{\lambda}_i:= \lambda_i (1-2 \rho a_i)$. If $\rho \left(a_{i}^{2} - \lambda_i^2\right) - a_i <0$ for all $i$:
\begin{enumerate}
    \item $\E \left[ Z_t\right] =\mathbf{\mathbf{\Tilde{E}}}(t) \mathbf{\mathbf{\Tilde{R}}}(t)  z \overset{t \rightarrow \infty}{=} 0$;
    \item The covariance matrix of $Z_t$ is equal to \begin{equation}
    \frac{\eta \sigma^2}{2}  \left[\begin{array}{ll} \mathbf{I}_d - \mathbf{E}(2t) & \mathbf{0}_d  \\  \mathbf{0}_d  &  \mathbf{I}_d - \mathbf{E}(2t) \end{array}\right] \bar{\Sigma} \overset{t \rightarrow \infty}{=} \frac{\eta \sigma^2}{2}  \bar{\Sigma}
\end{equation}
where $\bar{\Sigma}:= \diag(\mathbf{B},\mathbf{B})$ and $\mathbf{B}$ is defined as
\begin{equation}\label{mm:eq:SEGCovMatr}
    \diag{\left(  \frac{(1-\rho a_1)^2 + \rho^2 \lambda_1^2}{a_1 + \rho( \lambda_{1}^{2}-a_1^2)}, \cdots,  \frac{(1-\rho a_d)^2 + \rho^2 \lambda_d^2}{a_d + \rho( \lambda_{d}^{2}-a_d^2)} \right)}.
\end{equation}
\end{enumerate}
\end{theorem}
The covariance formula in Eq.~\ref{mm:eq:SEGCovMatr} is validated on the right of Figure~\ref{mm:fig:VarianceAndNoM} in Appendix~\ref{mm:app:Experiments}.

\paragraph{Role of $\rho$.} The exact solution shows that $\rho$ controls both the decay rate and the asymptotic variance. If one can choose $\rho_i$ for each coordinate:
\begin{enumerate}
    \item Eq.~\ref{mm:eq:SEGExpMatrix} implies that SEG converges only if $\rho_i \left(a_{i}^{2} - \lambda_i^2\right) - a_i <0$, and that $\rho_i \left(a_{i}^{2} - \lambda_i^2\right)<0$ is necessary to be faster than SGDA, meaning that \textbf{negative} $\rho_i$ might be convenient if $a_{i}>\lambda_i$;

\vspace{0.1cm}

    \item If $\rho_i$ has the correct sign, a \textbf{larger} absolute value implies \textbf{faster convergence};

\vspace{0.1cm}

    \item  Eq.~\ref{mm:eq:SEGCovMatr} implies that the asymptotic variance along the $i$-th coordinate $\mathbf{B}_{i,i}(\rho_i)$ \textbf{explodes} if $|\rho_i|$ is too \textbf{large} or if $ \rho_i \rightarrow \frac{-a_i}{\lambda_i^2-a_i^2}$ ;

\vspace{0.1cm}

    \item $B_{i,i}(\rho_i)$ is a convex function of $\rho_i$ whose minimum is realized at $\rho^{\text{V}}_i=\frac{1}{a_i + \lambda_i}$. However, if $\rho^{\text{V}}_i$ is \textbf{small}, it \textbf{slows down} the convergence.
\end{enumerate}
If one has to choose a single value of $\rho$:
\begin{enumerate}
    \item One has to carefully select it as it will (de)accelerate different coordinates based on its sign;

\vspace{0.1cm}

    \item The trace of $\mathbf{B}$ is a convex function of $\rho$, meaning that there is an optimal $\rho^{*}$ that minimizes it.
\end{enumerate}

\subsection{Exact Dynamics - SHGD}

\vspace{0.1cm}

\begin{theorem}[Exact Dynamics of SHGD] \label{mm:thm:SHGD_Dynamic_FBG_Insights}
Under the assumptions of Corollary~\ref{mm:thm:SHGD_SDE_Simplified_Insights}, we take the covariance of the noise on the gradients to be equal to $\sigma \mathbf{I}_d$ and have
    \begin{equation}
    Z_t = \mathbf{\mathbf{\Tilde{E}}}(t) \left( z + \sqrt{\eta} \sigma \int_{0}^t \mathbf{\mathbf{\Tilde{E}}}(-s) \mathbf{M} d W_s\right),
\end{equation}
    $\mathbf{\mathbf{\Tilde{E}}}(t)= \left[\begin{array}{ll} \mathbf{E}(t) & \mathbf{0}_d  \\  \mathbf{0}_d  & \mathbf{E}(t) \end{array}\right]$, $\mathbf{M}=\left[\begin{array}{ll} \mathbf{A} &  \mathbf{\Lambda}  \\ \mathbf{\Lambda}  & -\mathbf{A}  \end{array}\right] $,
where
\begin{equation}
    \mathbf{E}(t):= \diag{\left( e^{-\left(\lambda_{1}^{2}+a_{1}^{2}  \right)t}, \cdots, e^{-\left(\lambda_{d}^{2}+a_{d}^{2}  \right)t} \right)}.
\end{equation}

In particular, we have that

\begin{enumerate}
    \item $\E \left[ Z_t\right] = \mathbf{\mathbf{\Tilde{E}}}(t) z \overset{t \rightarrow \infty}{=} 0$;

\vspace{0.1cm}

    \item The covariance matrix of $Z_t$ is equal to \begin{equation}
    \eta \frac{\sigma^2 }{2}\left[\begin{array}{ll} \mathbf{I}_d - \mathbf{E}(2t) & \mathbf{0}_d  \\  \mathbf{0}_d  &  \mathbf{I}_d - \mathbf{E}(2t) \end{array}\right] \bar{\Sigma} \overset{t \rightarrow \infty}{=} \frac{\eta \sigma^2}{2}  \bar{\Sigma},
\end{equation}
where $\bar{\Sigma} := \diag(\mathbf{I}_d,\mathbf{I}_d)$.
\end{enumerate}
\end{theorem}

\newpage

\paragraph{SEG vs SHGD.}
\begin{enumerate}
    \item The curvature influences the convergence speed of SHGD, but unlike SEG, it does not affect the asymptotic covariance matrix;
    \item If $(\lambda_i^2-a_i^2)\rho^{H}_i > a_i^2 + \lambda_i^2 - a_i$, SEG exponentially decays \textbf{faster} than SHGD. However, this means that SEG has a \textbf{larger} asymptotic variance;
    \item If $\rho^{V}_i = \frac{1}{\lambda_i + a_i}$, SEG attains its lowest asymptotic variance $\frac{\eta \sigma^2\lambda_i}{2(a_i + \lambda_i)^2}$, which is smaller than $\frac{\eta \sigma^2}{2}$ reached by SHGD only if $a_i^2+\lambda_i^2-\lambda_i>0$;
    \item If $\lambda_{i}^{2}+a_{i}^{2} \sim 0$, SHGD is essentially stuck and SEG is intrinsically faster;
    \item If $a_i<0$, $Z=0$ is a \textit{bad saddle}. While SEG can escape it, SHGD is pulled towards it.
\end{enumerate}

\begin{figure}%
    \centering
    \subfloat{{\includegraphics[width=0.49\linewidth]{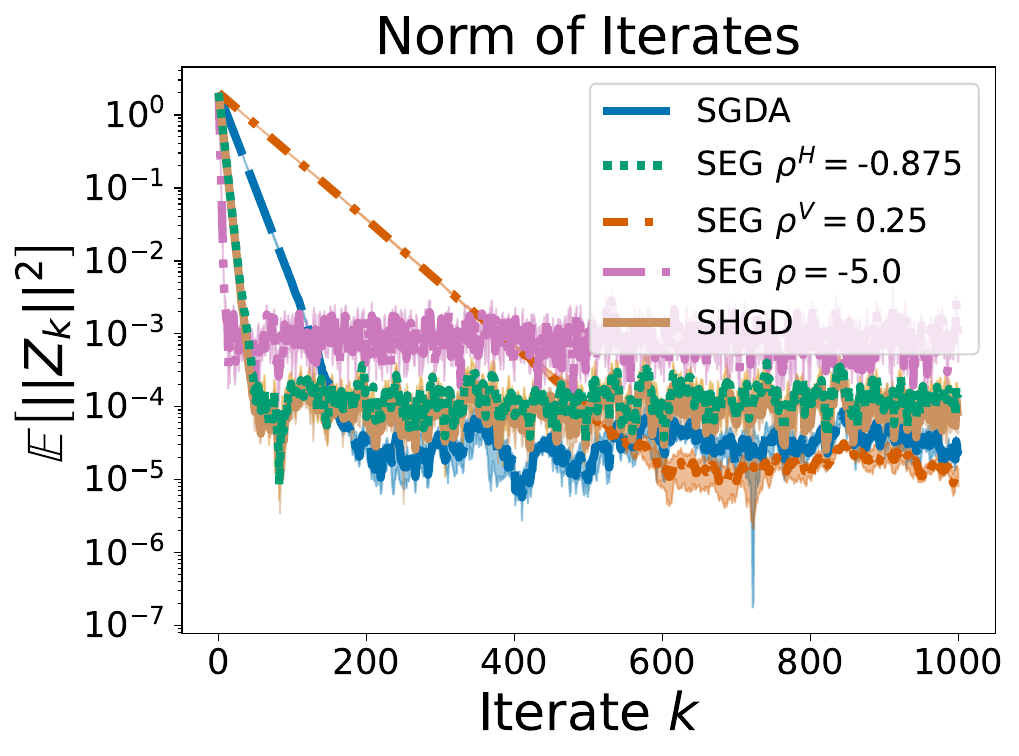} }}%
    \subfloat{{\includegraphics[width=0.49\linewidth]{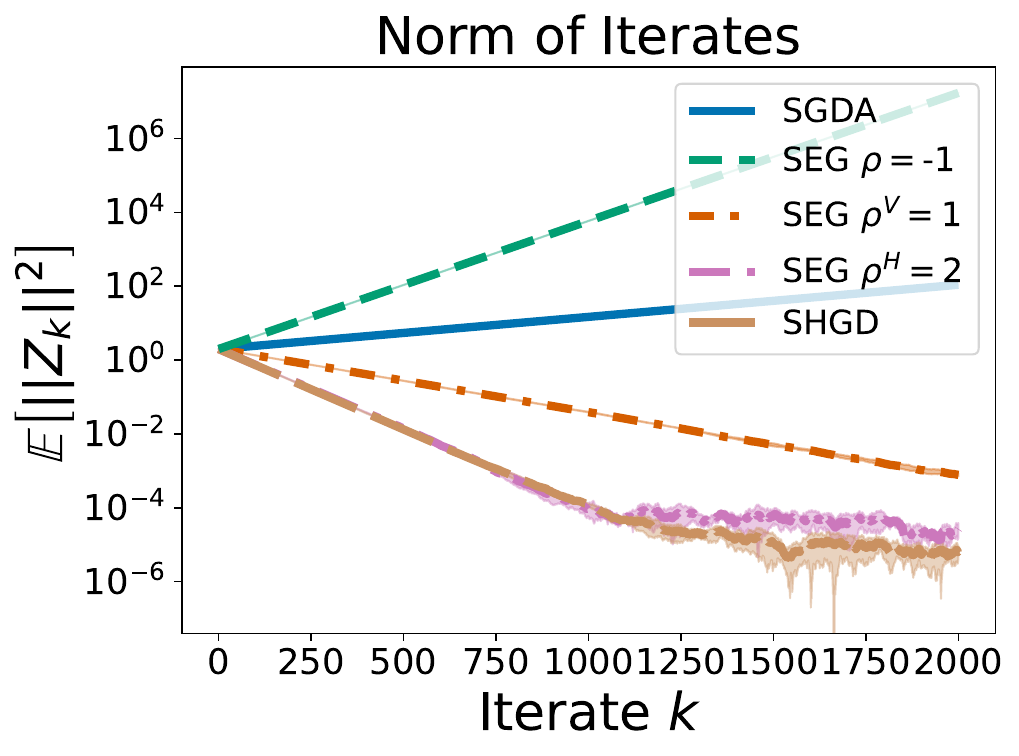} }}%
    \caption{Empirical validation of the comparison between SEG and SHGD on Generalized Games: (Left), $\rho^{V}$ and $\rho^{H}$ clearly meet the designated goals, sometimes \textbf{negative} values of $\rho$ are desirable, whereas positive values \textbf{slow down} the convergence. Large $|\rho|$ induces faster convergence, which in turn results in larger suboptimality. (Right), negative $\rho$ escapes the \textit{bad saddle} faster than SGDA, positive ones induce convergence, and $\rho^{H}$ even matches the decay of SHGD. In both experiments, $\eta=0.01$.}%
    \label{mm:fig:FBG_Comparison_Saddle}%
\end{figure}

\paragraph{Takeaway.} The exact formulas allowed us to carry out a one-to-one comparison of the two methods, shedding light on the role of $\rho$ in influencing the behavior of SEG w.r.t. SHGD. The interaction between the curvature and the noise implies that selecting $\rho_i$ is a trade-off between the speed of convergence and the asymptotic variance. There is no clear winner between SEG and SHGD, as they are recommended for different landscapes. An empirical validation is shown in Figure~\ref{mm:fig:FBG_Comparison_Saddle}.

\section{Conclusion}
\label{mm:sec:conclusion}

This chapter extended the drift-diffusion viewpoint from scalar minimization to minimax optimization. In this setting, the central object is not a loss gradient but a vector field, and the main difficulty is the rotational behavior induced by the interaction between the two players. The SDEs for SGDA, SEG, and SHGD provide a common language for comparing how different algorithms modify this vector field and how they reshape stochastic noise.

The comparison shows that SEG and SHGD use curvature in different ways. SEG introduces an \textit{implicit} correction through the extra step: in the \textit{aggressive} exploration regime $\rho=\mathcal{O}(\sqrt{\eta})$, this changes the drift by adding a stabilizing vector-field regularization and changes the diffusion through curvature-dependent noise. SHGD, instead, uses curvature \textit{explicitly} through the Hamiltonian. Its drift follows the Hamiltonian gradient, and its diffusion directly contains curvature-based information.

The Hamiltonian analysis then turns this structural comparison into convergence statements. The SDE generator separates a stabilizing drift term from a diffusion-induced error term. When the stochastic error scales with the Hamiltonian, the expected energy can decay to zero; when the error is bounded, the process typically reaches a noise floor unless a decreasing stepsize is used. On bilinear and generalized games, the exact solutions make the speed-performance trade-off explicit: increasing $\rho$ can accelerate SEG, but it can also increase the asymptotic variance or destabilize the dynamics; in some directions, a negative extra step is the natural stabilizing choice.

Together with Chapter~\ref{chap:sam}, this chapter closes the first part of the thesis. Chapter~\ref{chap:sam} showed how a sharpness-aware perturbation modifies both the drift and the diffusion of a scalar minimization method: curvature appears as an implicit regularizer and as Hessian-dependent noise. This chapter extended the same drift-diffusion lens to minimax dynamics, where the relevant object is no longer a scalar potential but a vector field. In this setting, SEG and SHGD use curvature in different ways, leading to different stability, variance, and speed-performance trade-offs. The next part keeps the same SDE methodology but shifts the mechanism under study. Rather than asking how geometric corrections reshape stochastic dynamics, it asks how adaptivity interacts with noise in shaping the dynamics of the optimizer.

\part{Noise Normalization and Adaptivity}
\label{part:adaptivity}
\begin{partintro}{Part II at a glance}

Part~\ref{part:geometry} studied how geometry shapes stochastic dynamics: curvature, sharpness, and rotation appeared explicitly in the drift and diffusion of the SDEs. Part~\ref{part:adaptivity} turns toward a different mechanism.  The focus is now on how the optimizer normalizes the stochastic signal before using it.  Thus, the central question is not only how much noise is present, but how sign operations, adaptive rescaling, and preconditioning change the way noise enters the effective dynamics.

Chapter~\ref{chap:adaptive} considers this question for SignSGD, RMSprop(W), and Adam(W). In SGD, gradient noise appears only through the diffusion term. In sign-based and adaptive methods, the SDEs show that normalization also changes the effective drift, so that noise affects convergence speed, stationary loss, robustness to heavy-tailed gradients, and hyperparameter scaling. Chapter~\ref{chap:dp} then keeps the normalization viewpoint but changes the source of stochasticity: the dominant noise is imposed externally by a privacy budget. In this setting, the same drift--diffusion decomposition explains why DP-SGD and DP-SignSGD exhibit different privacy-utility trade-offs and different learning-rate sensitivities.

Together, these two chapters establish the thesis's viewpoint on the interaction between noise and adaptivity: the drift shows how normalization changes the effective motion of the optimizer, while the diffusion and stationary laws show how the same noise scale leads to different loss floors, robustness properties, and tuning rules.

\end{partintro}


\chapter{Adaptive Methods: Noise Robustness and Scaling Laws}
\label{chap:adaptive}

\noindent\hfill
\begin{minipage}{0.70\textwidth}
\small\itshape \setlength{\parskip}{0.45em}

\textnormal{\textbf{Aurelien:}} ``We should understand adaptive methods with SDEs.''

\textnormal{\textbf{Antonio:}} ``Start with SignSGD.''

\textnormal{\textbf{Me:}} ``I already did. It took thirty seconds.''

\textnormal{\textbf{Antonio:}} ``And?''

\textnormal{\textbf{Me:}} ``And the SDE did not talk to me.''

\medskip

\textnormal{\hfill A few months later, with my daughter asleep in my arms, it hit me.}

\medskip

\textnormal{\textbf{Me:}} ``Ah. Now it talks... Time to write a paper!''
\end{minipage}

\vspace{1.25em}


Part~\ref{part:geometry} showed that SDEs can expose geometric mechanisms in stochastic optimization. This chapter opens Part~\ref{part:adaptivity} by shifting the focus from curvature corrections to adaptivity and normalization. Adaptive optimizers are among the main engines of modern deep learning, yet the mechanism by which they use stochastic gradients is still only partially understood. Adam, AdamW, and RMSprop are standard choices in large-scale training, while SignSGD is both a minimal model of normalization and a useful link to the compressed methods studied later in the thesis. The central question of this chapter is therefore not whether adaptivity works empirically, but what it does to the stochastic dynamics: how does normalization change convergence speed, stationary behavior, robustness to heavy-tailed noise, and the transfer of hyperparameters across noise scales?

In this chapter, we derive quantitatively accurate SDEs for SignSGD, RMSprop(W), and Adam(W). These models show that adaptive methods do not merely add a different diffusion term to an SGD-like motion. By rescaling the gradient, they also change the effective drift. For SignSGD this gives a sharp contrast with SGD: large or heavy-tailed noise slows the motion, but the stationary behavior and asymptotic loss scale more mildly with the noise level. For RMSpropW and AdamW, the interaction is richer: noise, curvature, and decoupled weight decay jointly stabilize the local dynamics.

The resulting SDEs are used not only as explanatory models but also as practical tools, as their analysis yields scaling laws for AdamW-type hyperparameters. The chapter's main message is that adaptivity is a form of noise shaping: it changes how noise affects both the speed of training and the distribution to which the algorithm settles.

\begin{guidingbox}
\textbf{Question.} How do adaptive optimizers behave under large, heavy-tailed, or weight-decay-coupled noise?

\textbf{Answer.} The SDEs show that adaptivity changes the role of noise in determining the dynamics of the optimizer. For SignSGD, RMSprop(W), and Adam(W), normalization feeds the noise scale into the effective drift, affecting convergence speed, stationary loss, and robustness to large or heavy-tailed gradient noise. For AdamW-type methods, the analysis further shows how curvature, noise, and decoupled weight decay combine to stabilize the local high-noise dynamics, and yields practical scaling laws for their hyperparameters.

\textbf{Reader payoff.} The chapter turns adaptivity from an empirical advantage into a precise noise-shaping mechanism. The reader learns why adaptive methods can move more slowly under large noise while still settling at more favorable loss levels, and how this mechanism leads to scaling laws for modern AdamW-like training.
\end{guidingbox}

\paperbasedon{Monzio Compagnoni et al., \textit{Adaptive Methods through the Lens of SDEs: Theoretical Insights on the Role of Noise} (ICLR 2025)}{Appendix~\ref{app:adaptive}}

\section{Introduction}\label{adp:sec:Introduction}

\vspace{-0.1cm}

Adaptive optimizers are central to the effective training of modern deep learning models. As in the rest of the thesis, we consider empirical-risk objectives of the form $\min_{x \in \R^d} f(x)$, where $f(x) := \frac{1}{N}\sum_{i=1}^N f_i(x)$ and $f,f_i:\R^d \to \R$ for $i=1,\dots,N$. The practical difficulty of selecting a single learning rate for stochastic gradient descent has made adaptive methods increasingly popular over the past decade. At a high level, these methods adjust the effective learning rate of each parameter using current or historical gradient information. RMSprop~\citep{hinton2012rmsprop}, Adam~\citep{kingma2014adam}, SignSGD~\citep{bernstein2018signsgd}, AdamW~\citep{loshchilov2018decoupled}, and many of their variants belong to this family. SignSGD is often introduced as a communication-efficient method for distributed learning~\citep{karimireddy2019errorfeedback}, but it is also a useful limiting case for understanding RMSprop and Adam~\citep{balles2018dissecting}. Adam and AdamW, in turn, have become standard optimizers for modern large language models, partly because they improve signal propagation during training~\citep{noci2022signal}.

Despite this empirical success, the theoretical picture remains incomplete. Recent work has clarified several aspects of adaptive optimization: \citet{zhang2020adaptive} showed how gradient clipping addresses heavy-tailed gradient noise, \citet{pan2023toward} related the success of Adam over SGD to sharpness, and \citet{yang2024two} showed that adaptive methods are more resilient to poor learning-rate tuning than SGD. At the same time, many optimization analyses focus on worst-case convergence rates. Such rates, for instance those of \citet{defossez2020simple}, are valuable, but they often do not quantify how the noise scale changes the effective dynamics, the stationary law, or the asymptotic loss. This is the gap addressed in this chapter.

\paragraph{What this chapter does.} The first part derives a first-order weak SDE for SignSGD under general smooth-density assumptions on the gradient noise. A Gaussian specialization then turns the SDE into an interpretable three-phase description of the dynamics. These phases quantify how the signal-to-noise ratio controls the transition from deterministic SignGD-like motion to a noise-dominated regime, and they allow us to compute loss bounds, asymptotic loss values, and stationary distributions. This gives a precise comparison with SGD. For SignSGD, the noise scale slows the convergence of both the loss and the iterates, because it appears inversely in the drift. At the same time, the asymptotic expected loss and the asymptotic variance of the iterates depend only linearly on the noise scale. This contrasts with SGD, where the same noise scale does not change the exponential rate in the leading SDE, but produces a quadratic dependence in the stationary loss and variance of the iterates. The same calculation also explains why SignSGD remains stable under certain infinite-variance noise models, whereas the corresponding SGD dynamics can diverge.

The second part derives improved SDEs for AdamW and RMSpropW. These models also recover Adam and RMSprop as byproducts, but the decoupled-weight-decay versions are the most informative for the questions of this chapter. They lead to refined batch-size scaling laws and to explicit asymptotic losses on convex quadratics. In vanilla Adam and RMSprop, the near-minimum role of noise resembles the SignSGD behavior: the noise scale enters the effective drift and changes the local motion. In AdamW and RMSpropW, however, decoupled weight decay interacts with noise and curvature in a different way. At high noise levels, the regularization term becomes an essential stabilizing mechanism rather than a minor additive correction. The derivation is carried out under weaker assumptions than earlier SDE models for Adam and RMSprop~\citep{zhou2020towards,Malladi2022AdamSDE}.

Finally, the experiments test both the SDE models and the predictions read from them. Euler--Maruyama simulations of the derived SDEs track SignSGD, RMSprop, Adam, RMSpropW, and AdamW on an MLP, a CNN, a ResNet, and a Transformer. For RMSprop and Adam, the resulting SDEs give a more accurate model than previous SDEs in the literature. The AdamW scaling-law prediction is then tested in a larger setting on a Pythia-like 160M language model~\citep{pythia} trained on $2.5B$/$10B$ tokens from the SlimPajama dataset~\citep{cerebras2023slimpajama}.

\section{Background on Adaptive Methods}
\label{adp:sec:RelatedWorks}

\paragraph{SDE models for adaptive methods.} The closest SDE models for adaptive optimization are those of \citet{Malladi2022AdamSDE}, who derived continuous-time descriptions of RMSprop and Adam and used them to motivate a batch-size scaling law. Their derivation is based on assumptions that are strongest in the high-noise, near-minimum regime; Appendix~\ref{adp:sec:BackgroundApp} discusses why this can limit the global validity of the associated scaling law. \citep{zhou2020towards} proposed a Lévy SDE for Adam, but the derivation uses random coefficients, which require restrictive conditions to be made rigorous \citep{kohatsu1997stochastic,bishop2019stability}. For AdamW, \citet{xie2022adaptive} and \citet{zhou2024towards} used SDE-type models to study adaptivity, momentum, and saddle behavior, but without the same weak-approximation guarantees used here. This chapter puts SignSGD, AdamW, and RMSpropW under the same approximation framework and uses the resulting equations to read off noise dependence, stationary behavior, and scaling laws.

\paragraph{Noise robustness of adaptive methods.} A second line of work explains adaptive methods through their interaction with noisy or heavy-tailed gradients. \citep{zhang2020adaptive} linked the empirical gap between SGD and Adam in language modeling to heavy-tailed gradient noise, and gradient clipping has long been used as a practical response to such noise \citep{pascanu2013difficulty,zhang2019gradient,mai2021stability,puchkin2024breaking}. \citet{kunstner2024heavy} further connected heavy-tailed behavior in language models to class imbalance and showed empirically that Adam and SignSGD adapt better to this phenomenon. Existing convergence analyses for Adam, RMSprop, AdamW, SignSGD, and Signum typically impose bounded, weak-growth, coordinate-wise, or sub-Gaussian noise assumptions \citep{de2018convergence,zaheer2018adaptive,chen2018convergence,defossez2020simple,zhang2022adam,wang2024provable,hong2023high,wang2023closing,li2023convergence,bernstein2018signsgd,zhou2022win,zhou2024towards}. These results are important for convergence, but they usually do not quantify how the noise scale changes the drift, the convergence speed, or the stationary law. This is precisely the gap addressed by the SDE calculations below.

\section{Formal Statements \& Insights: The SDEs}\label{adp:sec:Insights}

We now present the SDEs for SignSGD, AdamW, and RMSpropW that will be used throughout the chapter. All statements in this section use the weak-approximation framework introduced in Chapter~\ref{chap:background}; the complete formal statements and proofs are deferred to Appendix~\ref{app:adaptive}.

\paragraph{Assumptions and notation.} All processes are defined on a filtered probability space $\left(\Omega, \mathcal{F}, \{\mathcal{F}_t\}_{t\ge0}, \mathbb{P}\right)$. Mini-batches $\gamma$ have size $B\geq 1$ and are modeled as i.i.d.~random variables uniformly distributed on $\{1,\dots,N\}$. We write

\vspace{0.1cm}

\begin{equation}
    \nabla f_{\gamma}(x) := \frac{1}{B} \sum_{i\in \gamma} \nabla f_i(x)=\nabla f(x)+Z(x),
\end{equation}

\vspace{0.1cm}

where $Z(x)$ is the batch noise and $\E[Z(x)]=0$. Whenever the second moment exists, we denote $Cov(Z(x))=\Sigma(x)$; except in the explicit infinite-variance setting, $\sqrt{\Sigma(x)}$ is assumed to be bounded, Lipschitz, to satisfy affine growth, and to have derivatives with at most polynomial growth, as in \citet[Definition~2.5]{Malladi2022AdamSDE}. For the SignSGD approximation we also assume that $Z(x)$ admits a bounded smooth density with integrable derivatives. This smooth-density condition is the technical assumption that makes it possible to treat the discontinuity of the sign map without forcing the noise to be Gaussian. A common assumption in the SDE literature is indeed to model $Z(x)$ as Gaussian\footnote{See \citet{jastrzkebski2017three} for a justification of this approximation.} \citep{ahn2012bayesian,chen2014stochastic,mandt2016variational,mandt2017stochastic,zhu2019anisotropic,wu2020noisy,Xie2021}; in several works this is further specialized to Gaussian noise with constant covariance matrix \citep{li2017stochastic,mertikopoulos2018convergence,raginsky2012continuous,zhu2019anisotropic,mandt2016variational,ahn2012bayesian,jastrzkebski2017three}. The assumptions used here include these standard models, but also allow us to discuss heavy-tailed distributions such as Student's t noise when the role of infinite variance is studied below. For stationary laws near a minimizer, we use the usual local quadratic approximation $f(x)=\frac{1}{2}x^{\top}Hx$, as commonly done in the literature~\citep{ge2015escaping,levy2016power,jin2017escape,poggio2017theory,mandt2017stochastic,compagnoni2023sde}. Throughout, $\eta>0$ denotes the stepsize, the $\beta$s denote momentum parameters, $\theta>0$ is the~(decoupled) $L^2$-regularization parameter, $\epsilon>0$ is the numerical-stability constant, and $W_t$ is a Brownian motion.

\begin{figure}%
   \centering
    \subfloat{{\includegraphics[width=0.49\linewidth]{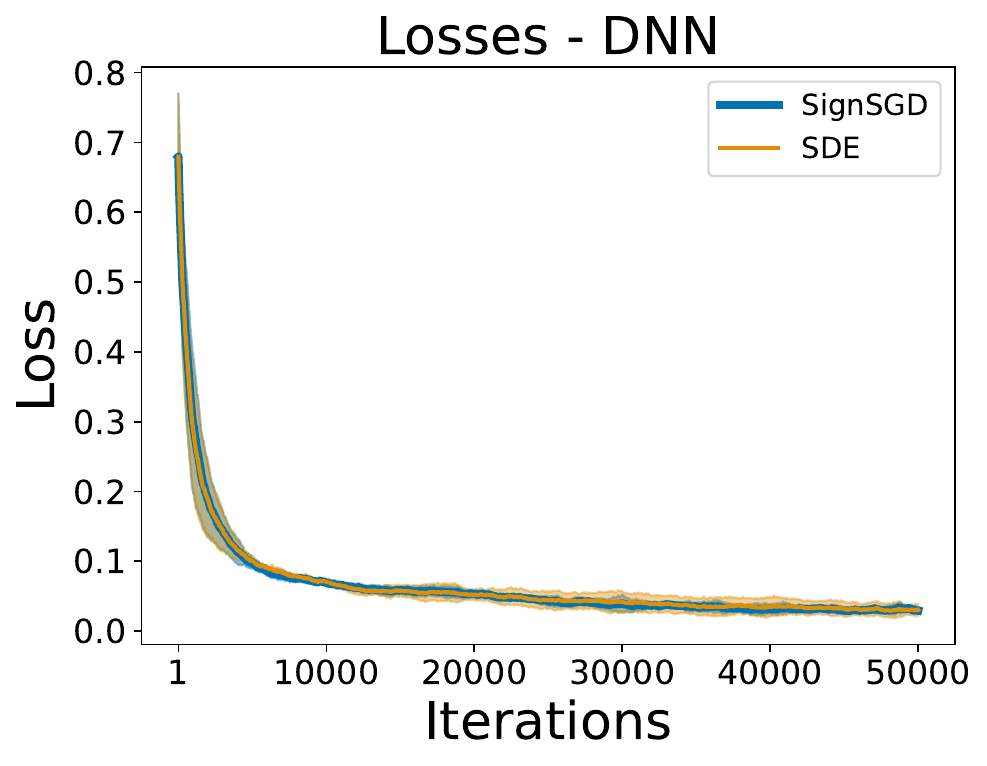} }}%
    \subfloat{{\includegraphics[width=0.49\linewidth]{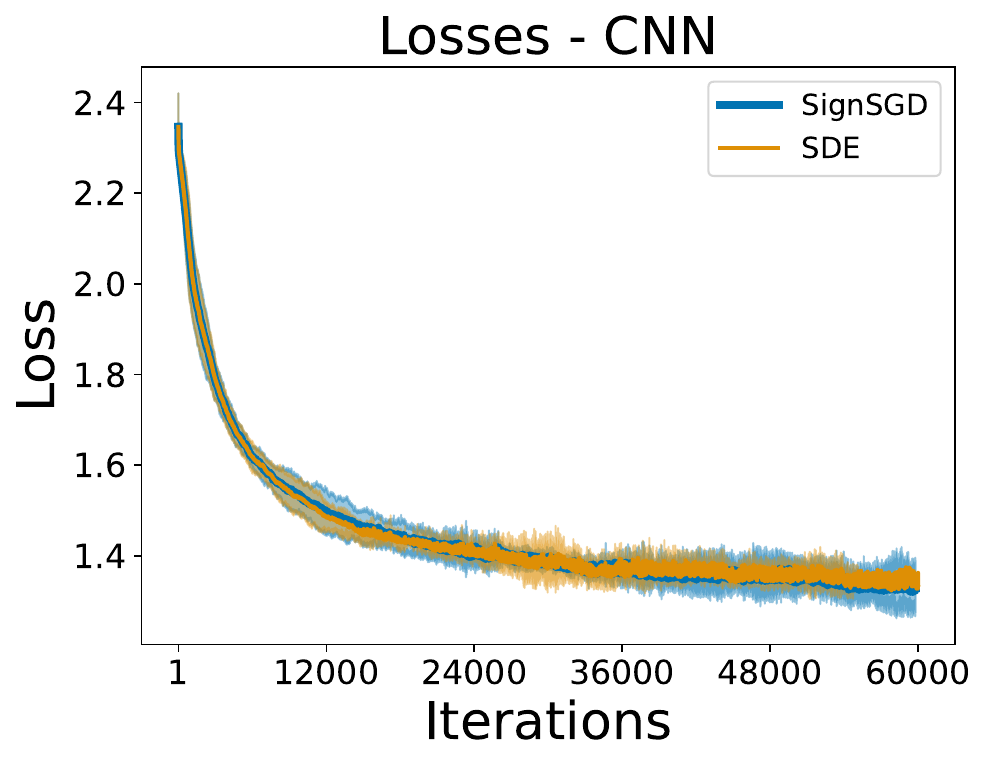} }} \\
    \subfloat{{\includegraphics[width=0.49\linewidth]{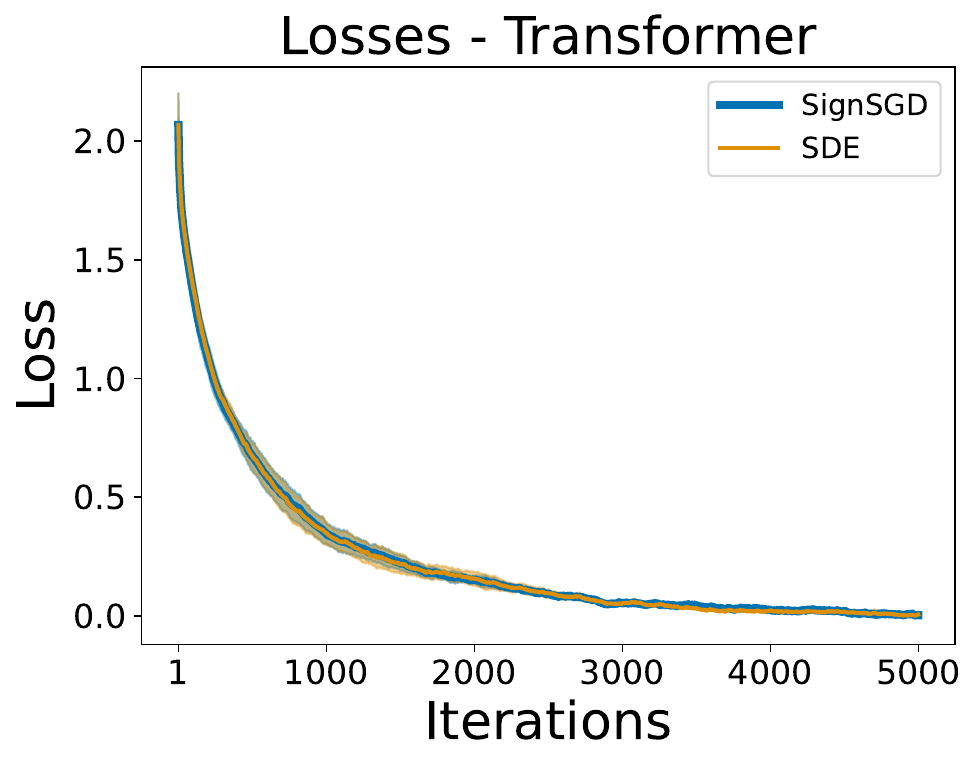} }}%
    \subfloat{{\includegraphics[width=0.49\linewidth]{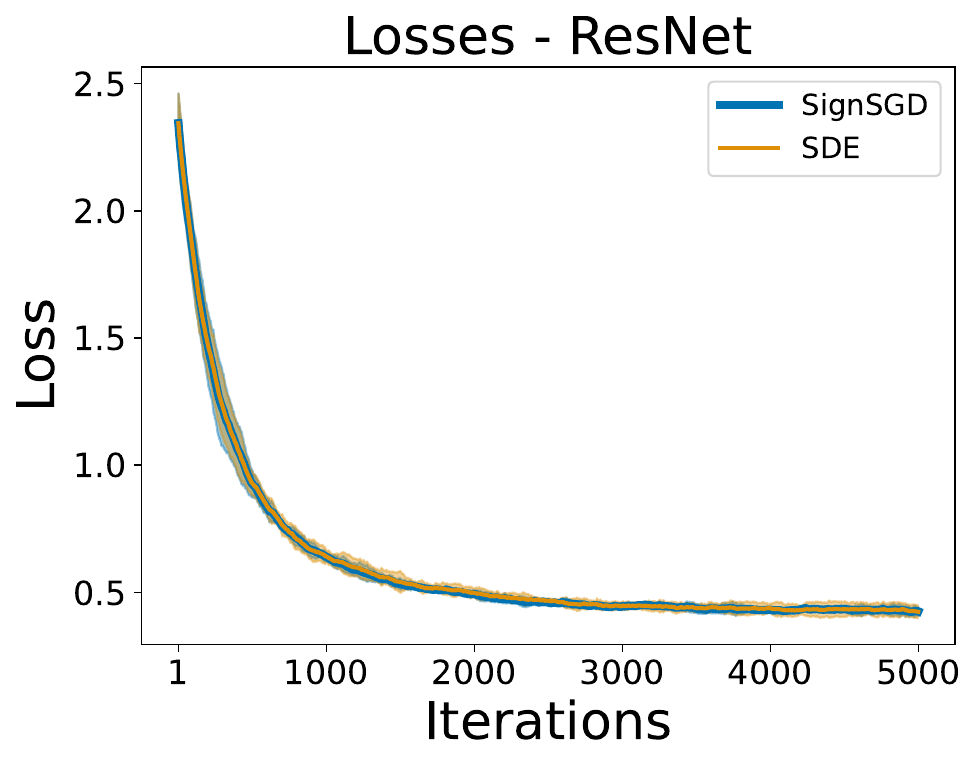} }}%
    \caption{Comparison between SignSGD and its SDE in terms of $f(x)$. The SDE tracks the optimizer on several architectures, datasets, and hyperparameters: DNN on the Breast Cancer dataset (Top-Left), CNN on MNIST (Top-Right), Transformer on MNIST (Bottom-Left), and ResNet on CIFAR-10 (Bottom-Right). All details are presented in Appendix~\ref{adp:sec:Exper}.}%
    \label{adp:fig:SignSGD_SDE_Validation}%
\end{figure}

\vspace{0.3cm}

\subsection{SignSGD SDE}

\vspace{0.1cm}

We start with SignSGD because it isolates the effect of coordinate-wise normalization in its most elementary form, and because the resulting SDE reveals particularly transparently how gradient noise reshapes the optimizer's drift and diffusion. The discrete update is

\vspace{-0.1cm}

\begin{align} \label{adp:eq:SignSGD_Discr_Update}
x_{k+1} = x_k - \eta \sign \left( \nabla f_{\gamma_k }(x_k) \right).
\end{align}

\vspace{-0.1cm}

\begin{theorem}[Informal Statement of Theorem~\ref{adp:thm:SignSGD_SDE}] \label{adp:thm:SignSGD_SDE_Insights_Full}
Under sufficient regularity conditions, the solution of the following SDE is an order $1$ weak approximation of the discrete update of SignSGD:
\begin{align}\label{adp:eq:SignSGD_SDE_Full_Insights}
d X_t = - (1 - 2 \mathbb{P}(\nabla f_{\gamma}(X_{t})<0)) dt + \sqrt{\eta} \sqrt{\bar\Sigma (X_t)} d W_t,
\end{align}

\vspace{-0.3cm}

where $\bar\Sigma(x)$ is the noise covariance $\bar\Sigma(x) = \E[\xi_{\gamma}(x)\xi_{\gamma}(x)^\top]$, and $\xi_{\gamma}(x):= \sign (\nabla f_{\gamma}(x)) - 1 + 2 \mathbb{P}(\nabla f_{\gamma}(x)<0)$ is the noise of $ \sign\left(\nabla f_{\gamma}(x) \right)$.
\end{theorem}

For interpretability, we next specialize Theorem~\ref{adp:thm:SignSGD_SDE_Insights_Full} to Gaussian batch noise with constant diagonal covariance, a common modeling choice in stochastic optimization~\citep{li2017stochastic,mertikopoulos2018convergence,raginsky2012continuous,zhu2019anisotropic,mandt2016variational,ahn2012bayesian,jastrzkebski2017three}. This specialization is not needed for the general approximation above, but it turns the mean sign into an error function and makes the signal-to-noise structure explicit. Figure~\ref{adp:fig:SignSGD_SDE_Validation} empirically validates the model on several neural-network architectures.

\begin{corollary}[Informal Statement of Corollary~\ref{adp:thm:SignSGD_SDE_Simplified}] \label{adp:thm:SignSGD_SDE_Simplified_Insights}
Under the assumptions of Theorem~\ref{adp:thm:SignSGD_SDE_Insights_Full}, assuming the stochastic gradient is $\nabla f_{\gamma}(x) = \nabla f(x) + Z$ such that $Z \sim \mathcal{N}(0, \Sigma) $, $\Sigma = \diag(\sigma_1^2, \cdots, \sigma_d^2)$, the following SDE provides a $1$ weak approximation of the discrete update of SignSGD

\vspace{-0.5cm}

{\small
\begin{align}
\label{adp:eq:SignSGD_SDE_Simplified_Insights}
d X_t = - \erf \left( \frac{\Sigma^{-\frac{1}{2}} \nabla f(X_t)}{\sqrt{2}} \right) dt + \sqrt{\eta} \sqrt{I_d -\diag \left( \erf \left(\frac{\Sigma^{-\frac{1}{2}} \nabla f(X_t)}{\sqrt{2}} \right) \right)^2} d W_t,
\end{align}}

\vspace{-0.4cm}

\noindent where the error function is $\erf(x):=\frac{2}{\sqrt{\pi}} \int_0^x e^{-t^2} dt$, and the square is applied component-wise.
\end{corollary}

\begin{figure}[H]
    \centering
    \includegraphics[width=0.95\linewidth]{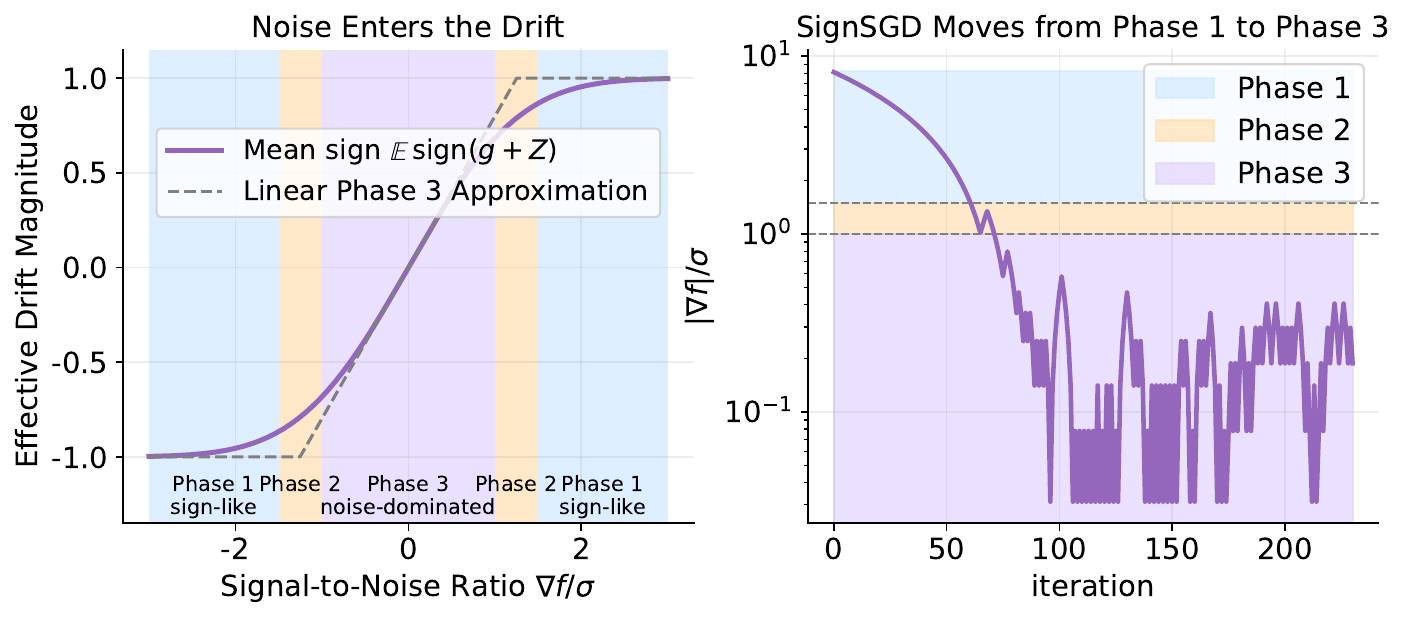}
    \vspace{-2mm}
    \caption{
    \textbf{Signal-to-noise phases of SignSGD.}
    \textbf{Left:} For a one-dimensional Gaussian-noise model \(g+Z\), with \(Z\sim\mathcal N(0,\sigma^2)\), the mean sign update is
    \(\mathbb E[\sign(g+Z)]=\erf((g/\sigma)/\sqrt{2})\).
    Thus, the effective drift is controlled by the signal-to-noise ratio \(g/\sigma\): for large ratios it saturates and behaves like deterministic SignGD, while for small ratios it becomes approximately linear, \(\sqrt{2/\pi}\,g/\sigma\), corresponding to the noise-dominated regime.
    \textbf{Right:} An illustrative SignSGD run on a one-dimensional quadratic shows how the ratio \(|\nabla f|/\sigma\) decreases as the iterate approaches the minimizer, moving the dynamics from the sign-like Phase~1 through the transition Phase~2 and into the noise-dominated Phase~3.
    }
    \label{adp:fig:SignPhases}
\end{figure}

\begin{figure}[H]
    \centering
    \subfloat{{\includegraphics[width=0.49\linewidth]{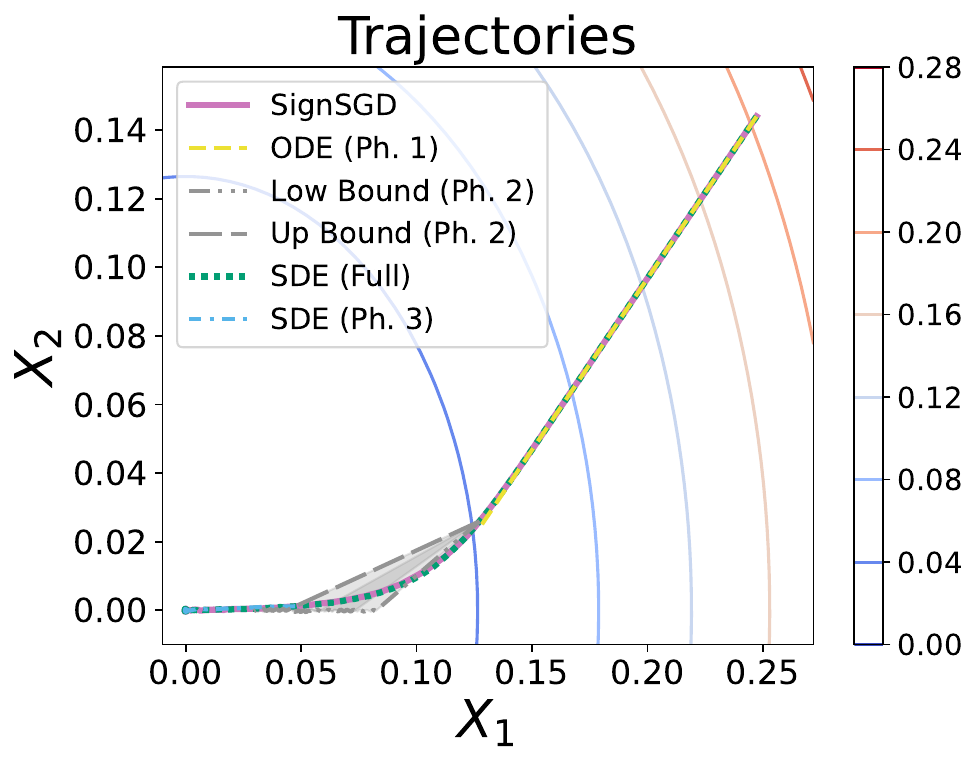} }}%
    \subfloat{{\includegraphics[width=0.49\linewidth]{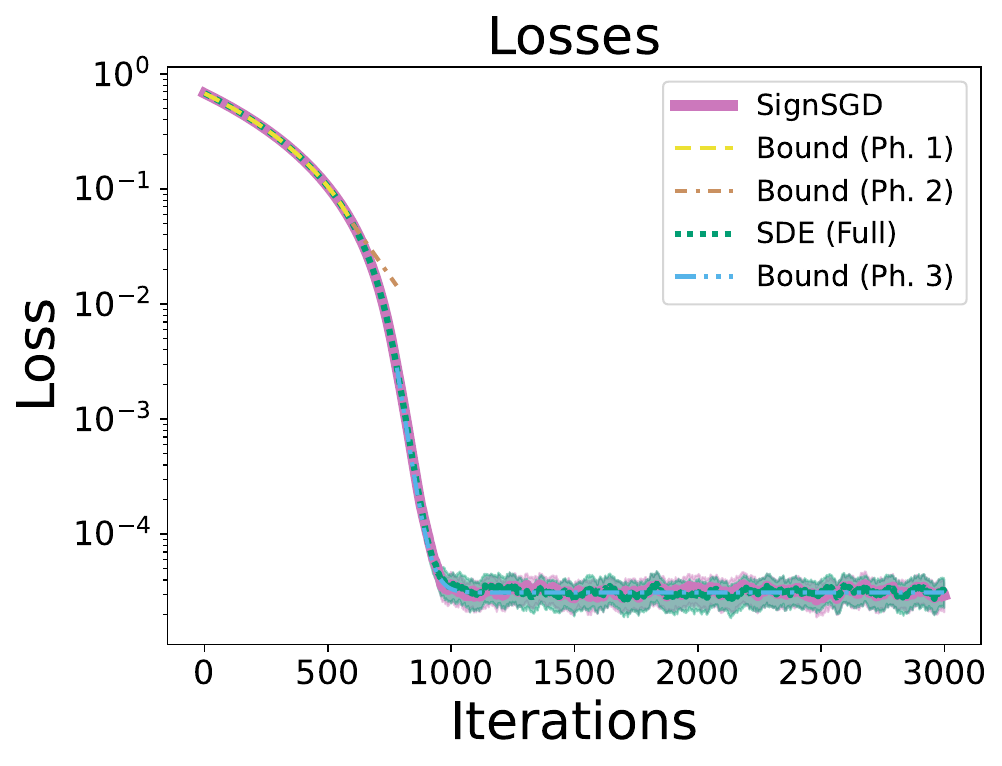} }} \\
    \subfloat{{\includegraphics[width=0.49\linewidth]{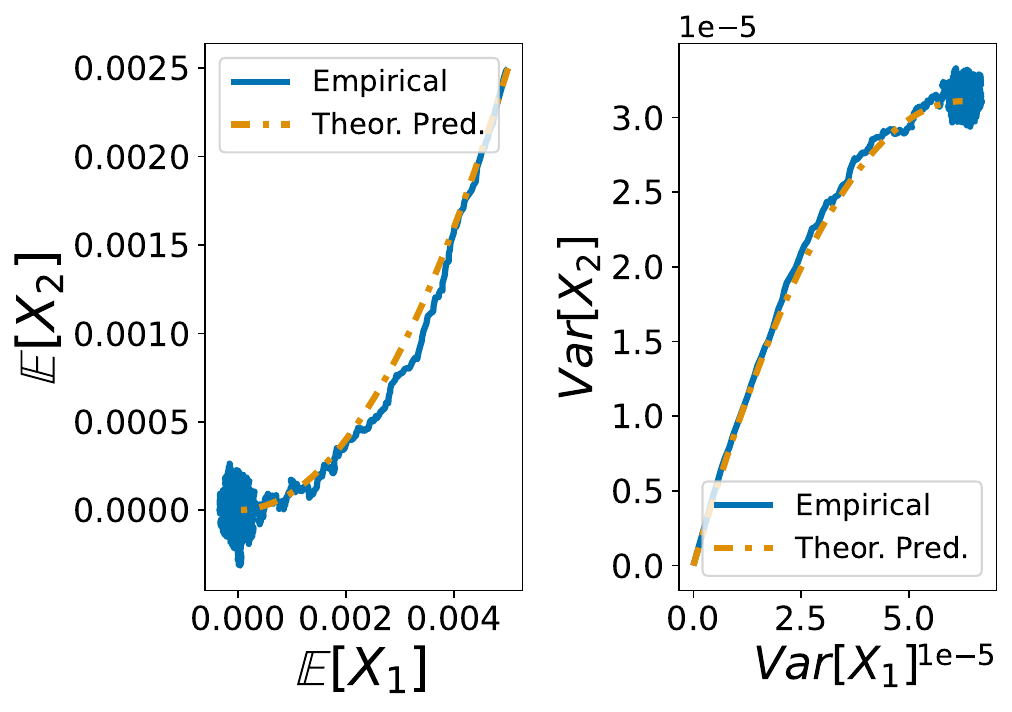} }}%
    \subfloat{{\includegraphics[width=0.49\linewidth]{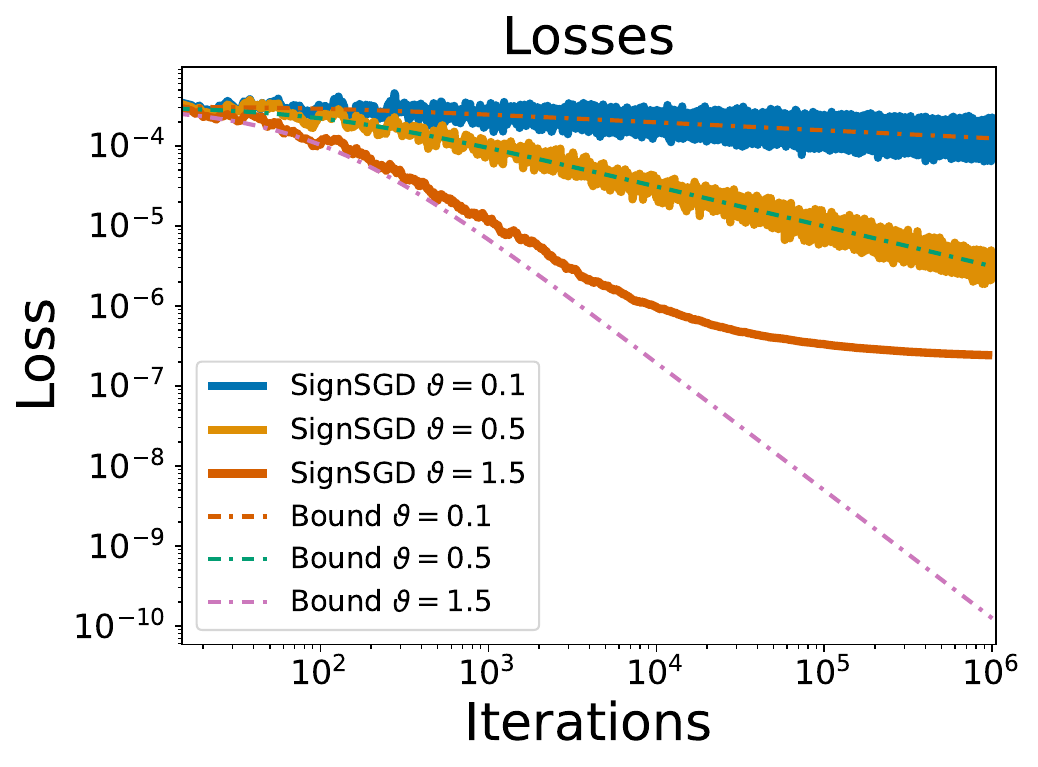} }}%
   \caption{\textbf{Phases of SignSGD}: The ODE of Phase 1 and SDE of Phase 3 overlap with the ``Full'' SDE as per \textbf{Lemma~\ref{adp:lemma:three_phases_Insights}}. In Phase 2, the dynamics satisfies the prescribed bounds (Top-Left); \textbf{Phases of the Loss}: The bounds derived in \textbf{Lemma~\ref{adp:lemma:SignSGD_dynam_loss_Insights}} for the loss during the different phases correctly track the loss evolution (Top-Right); The \textbf{dynamics of the moments} of $X_t$ predicted in \textbf{Lemma~\ref{adp:lemma:SignSGD_StaDistr_insights}} track the empirical ones (Bottom-Left); If the \textbf{schedulers} satisfy the condition in \textbf{Lemma~\ref{adp:lemma:Schedulers_Insights}}, the loss decays to $0$ as prescribed. If not, the loss does not converge to $0$ (Bottom-Right): Here, $\eta^\vartheta_t = \frac{1}{(t+1)^{\vartheta}}$ for $\vartheta \in \{\frac{1}{10}, \frac{1}{2}, \frac{3}{2}\}$. For each figure, $f(x) = \frac{x^{\top}H x}{2}$ for $H = \diag(1,2)$, $\eta =0.001$, and $\Sigma = \sigma^2 I_2$ where $\sigma = 0.1$.}%
    \label{adp:fig:SignSGD_Results_Validation}%
\end{figure}

While Eq.~\ref{adp:eq:SignSGD_SDE_Simplified_Insights} may appear intricate at first glance, it becomes apparent upon closer inspection that the properties of the $\erf(\cdot)$ function enable a detailed exploration of the dynamics of SignSGD: the error function interpolates between two regimes. Far from a minimizer, the sign is almost deterministic; close to a minimizer, the stochasticity of the gradient dominates. Figure~\ref{adp:fig:SignPhases} illustrates this interpolation and the resulting phase structure. The next lemma makes this decomposition precise, while the top-left panel of Figure~\ref{adp:fig:SignSGD_Results_Validation} later verifies it on a convex quadratic.

\vspace{-0.2cm}

\begin{lemma} \label{adp:lemma:three_phases_Insights}
Under the assumptions of Coroll.~\ref{adp:thm:SignSGD_SDE_Simplified_Insights},  $Y_t := \frac{\Sigma^{-\frac{1}{2}} \nabla f(X_t)}{\sqrt{2}}$, $\vert \cdot \vert $ applied element-wise, and some constants\footnote{See Lemma~\ref{adp:lemma:three_phases} for their definitions.} $m \in \mathbb{R}^{+}$, $\mathbf{q}^{+} \in \mathbb{R}^d$, $\mathbf{q}^{-} \in \mathbb{R}^d$, the dynamics of SignSGD exhibits three \textbf{phases}:
    \begin{enumerate} 
        \item \textbf{Phase 1:} If $ \left\vert Y_t  \right\vert>\frac{3}{2}$, the SDE coincides with the ODE of SignGD:
        \begin{equation} \label{adp:sde:signsgd_ph1_Insights}
            d X_t = - \sign ( \nabla f(X_t)) dt;
        \end{equation}
        \vspace{-0.6cm}
        \item \textbf{Phase 2:}  If $ 1 < \left\vert Y_t \right\vert< \frac{3}{2}$:
        \begin{enumerate}
            \item $ -m Y_t - \mathbf{q}^{+} \leq \frac{d \E \left[ X_t \right]}{dt}  \leq -m Y_t - \mathbf{q}^{-}$;
            \item For any $a>0$, $\mathbb{P}\left[ \lVert X_t - \E \left[ X_t \right] \rVert^2_2 > a \right] \leq \frac{\eta}{a} \left( d - \lVert  m Y_t + \mathbf{q}^{-} \rVert^2_2\right)$;
        \end{enumerate}
        \item \textbf{Phase 3:} If $ \left\vert Y_t \right\vert<1$, the SDE is

        \vspace{-0.4cm}
        
        \begin{equation} \label{adp:sde:signsgd_ph3_Insights}
            d X_t = - \sqrt{\frac{2}{\pi}} \Sigma^{-\frac{1}{2}} \nabla f(X_t) dt + \sqrt{\eta} \sqrt{I_d - \frac{2}{\pi}\diag \left(\Sigma^{-\frac{1}{2}} \nabla f(X_t) \right)^2} d W_t.
        \end{equation}
    \end{enumerate}
\end{lemma}

\textbf{Remark:} \textit{For ease of reading}, we will \textit{informally} refer to the gradient $\nabla f(x)$ as the ``signal'' and to $\Sigma$ as the ``noise''. More precisely, when we speak of the noise scale, we refer to $\Sigma^{\frac{1}{2}}$, or equivalently to $\sigma$ in the isotropic case $\Sigma=\sigma^2 I_d$. Then, Lemma~\ref{adp:lemma:three_phases_Insights} tells us that the behavior of SignSGD depends on the size of the ``signal-to-noise'' ratio. In particular, the SDE itself shows that in Phase 3, the inverse of the noise scale $\Sigma^{-\frac{1}{2}}$ premultiplies $\nabla f(x)$, affecting the rate of descent. This is the structural contrast with SGD, whose SDE is $d X_t = - \nabla f(X_t) dt + \sqrt{\eta}\Sigma^{\frac{1}{2}}dW_t$ and whose noise covariance appears only in the diffusion. The next lemmas quantify this difference at the level of the loss and the stationary law.

\begin{lemma}\label{adp:lemma:SignSGD_dynam_loss_Insights}
Let $f$ be $\mu$-strongly convex, $Tr(\nabla^2 f(x)) \leq \mathcal{L}_{\tau}$, $\sigma_{\text{max}}^2$ be the maximum eigenvalue of $\Sigma$, and $S_t:=f(X_t) - f(X_*)$. Then, during
\begin{enumerate}
    \item \textbf{Phase 1}, $S_t \leq \frac{1}{4} \left( \sqrt{\mu}t - 2 \sqrt{S_0}\right)^2$, so SignSGD stays in this phase for at most $t_* = 2 \sqrt{\frac{S_0}{\mu}}$;
    \item \textbf{Phase 2} as $\Delta:= \left( \frac{m}{\sqrt{2}\sigma_{\text{max}}} + \frac{\eta \mu m^2}{4 \sigma_{\text{max}}^2} \right)$:
    \begin{equation}
        \E[S_t] \leq S_0 e^{- 2 \mu \Delta t} + \frac{\eta}{2} \frac{ \left(\mathcal{L}_{\tau} - \mu d \hat{q}^2  \right)}{2 \mu \Delta} \left(1 - e^{- 2 \mu \Delta t}\right);
    \end{equation}
    \item \textbf{Phase 3} as $\Delta:= \left(\sqrt{\frac{2}{\pi}} \frac{1}{\sigma_{\text{max}}} + \frac{\eta}{\pi} \frac{\mu}{\sigma_{\text{max}}^2}\right)$:
    \begin{equation}
         \E[S_t] \leq S_0 e^{- 2 \mu \Delta t} +  \frac{\eta}{2} \frac{\mathcal{L}_{\tau}}{ 2 \mu \Delta} \left(1 - e^{- 2 \mu \Delta t}\right).
    \end{equation}
\end{enumerate}
\end{lemma}

Phase~1 recovers the deterministic SignGD behavior of Eq.~\ref{adp:sde:signsgd_ph1_Insights}; this explains the fast initial decrease often observed for sign-type and adaptive methods, consistently with the analysis of SignGD in \citep{ma2022qualitative}. As the signal weakens relative to the noise, the trajectory enters Phase~2 and then Phase~3, where the loss decays exponentially toward an asymptotic loss level: As a practical example, we verify the dynamics of the expected loss around a minimum in the top-right of Figure~\ref{adp:fig:SignSGD_Results_Validation}.

\begin{lemma}\label{adp:lemma:SGDLoss}
For SGD, the expected loss satisfies: $\E[S_t] \leq S_0 e^{- 2 \mu t} + \frac{\eta}{2} \frac{\mathcal{L}_{\tau} \sigma_{\text{max}}^2}{2 \mu} \left(1 - e^{- 2 \mu t}\right)$.
\end{lemma}
The comparison with SGD isolates the main trade-off. In Phases~2 and~3, increasing $\sigma_{\text{max}}$ slows the exponential convergence of SignSGD, while the SGD rate is unaffected by this noise scale. At the same time, the SignSGD loss floor is much less sensitive to large noise: in Phase~3 its asymptotic value scales like  $\sigma_{\text{max}}$, whereas the SGD loss is quadratic in $\sigma_{\text{max}}$.

Additionally, we characterize the stationary distribution of SignSGD around a minimum. To do this, we study the behavior of SignSGD on a quadratic loss function, which is a common approach in the literature~\citep{ge2015escaping,levy2016power, jin2017escape, poggio2017theory, mandt2017stochastic,compagnoni2023sde}. Empirical validation is provided in the bottom-left of Figure~\ref{adp:fig:SignSGD_Results_Validation}.

\begin{lemma}
\label{adp:lemma:SignSGD_StaDistr_insights}
Let $H = \diag (\lambda_1, \dots, \lambda_d)$ and $M_t:=e^{-2 \left(\sqrt{\frac{2}{\pi}} \Sigma^{-\frac{1}{2}}H + \frac{\eta}{\pi} \Sigma^{-1} H^2 \right) t}$. Then,
\begin{enumerate}[leftmargin=*]
    \item $\E  \left[ X_t \right] = e^{- \sqrt{\frac{2}{\pi}} \Sigma^{-\frac{1}{2}} H t} X_0$;
    \item $ Cov\left[ X_t \right] = \left( M_t - e^{-2 \sqrt{\frac{2}{\pi}} \Sigma^{-\frac{1}{2}} H t} \right) X_0^2 + \frac{\eta}{2} \left( \sqrt{\frac{2}{\pi}} I_d + \frac{\eta}{\pi} H \Sigma^{-\frac{1}{2}}\right)^{-1} H^{-1} \Sigma^{\frac{1}{2}} \left( I_d - M_t \right)$.
\end{enumerate}
\vspace{-1mm}
Consequently, the stationary distribution of SignSGD is:
\vspace{-0.1cm}
{\small
\begin{equation*}
\left(\mathbb{E} [X_\infty], Cov[X_\infty]\right)=\left(0, \frac{\eta}{2} \left( \sqrt{\frac{2}{\pi}} I_d + \frac{\eta}{\pi} H \Sigma^{-\frac{1}{2}}\right)^{-1} H^{-1} \Sigma^{\frac{1}{2}}  \right).
\end{equation*}}
\end{lemma}

\begin{lemma}\label{adp:lemma:SGD_StatDistr}
Under the assumptions of Lemma~\ref{adp:lemma:SignSGD_StaDistr_insights}, the stationary distribution for SGD is:

$\quad\quad \E  \left[ X_t \right] = e^{-H t} X_0 \overset{t \rightarrow \infty}{\rightarrow} 0 \quad \text{ and } \quad  Cov\left[ X_t \right] = \frac{\eta}{2} H^{-1} \Sigma \left(I_d -e^{-2H t} \right) \overset{t \rightarrow \infty}{\rightarrow} \frac{\eta}{2} H^{-1} \Sigma$.
\end{lemma}

As we observed above, larger noise slows the convergence rate of the iterates of SignSGD, while it does not impact that of SGD. Additionally, while both covariance matrices essentially scale inversely to the Hessian, that of SignSGD scales with $\Sigma^{\frac{1}{2}}$ while that of SGD scales with $\Sigma$.

We conclude this section by presenting a condition on the stepsize scheduler that ensures the asymptotic convergence of the expected loss to $0$ in Phase 3. For general schedulers, we characterize precisely the speed of convergence and the factors influencing it. Empirical validation is provided in the bottom-right of Figure~\ref{adp:fig:SignSGD_Results_Validation}.

\vspace{0.2cm}

\begin{lemma}\label{adp:lemma:Schedulers_Insights}
    Under the assumptions of Lemma~\ref{adp:lemma:SignSGD_dynam_loss_Insights}, any stepsize scheduler $\eta_t$ such that
    \begin{equation}
        \int_0^\infty \eta_s ds = \infty \text{ and } \lim_{t \rightarrow \infty} \eta_t = 0 \implies
        \E[f(X_t) - f(X_*)] \overset{t \rightarrow \infty}{\rightarrow} \lesssim \frac{\mathcal{L}_{\tau}\sigma_{\text{max}}}{4 \mu} \sqrt{\frac{\pi}{2}} \eta_t \overset{t \rightarrow \infty}{\rightarrow}  0.
    \end{equation}
\end{lemma}

Under the same conditions, SGD satisfies $\E[f(X_t) - f(X_*)] \overset{t \rightarrow \infty}{\rightarrow} \lesssim \frac{\mathcal{L}_{\tau}\sigma_{\text{max}}^2}{4 \mu} \eta_t \overset{t \rightarrow \infty}{\rightarrow}  0$, so the quadratic noise dependence of SGD remains visible even when both methods converge to zero.

\paragraph{Takeaway.} As noted in \citet{bernstein2018signsgd}, the ``signal-to-noise'' ratio is key in determining the dynamics of SignSGD. The SDE clarifies the mechanism: compared with SGD, noise enters not only the diffusion but also the effective drift. Consequently, it affects the convergence rate of the iterates, the covariance dynamics, and the expected loss. At the same time, the asymptotic loss value and covariance of the iterates scale in $\Sigma^{\frac{1}{2}}$ for SignSGD, whereas they scale in $\Sigma$ for SGD. Thus, low noise gives SignSGD a faster and steadier decrease close to minima, while SGD can converge to lower loss values. At high noise levels, the comparison reverses: SignSGD becomes more resilient because normalization prevents the loss floor and stationary covariance from growing quadratically with the noise scale.

\subsubsection{Heavy-tailed noise}

The same calculation can be repeated when the batch noise is heavy-tailed. This matters because one of the motivations for adaptive methods is precisely their empirical stability under heavy-tailed gradients. We model $Z(x)$ with a Student's t distribution and, in particular, include the case of infinite variance.

\vspace{0.2cm}

\begin{lemma}\label{adp:lemma:SignSGD_SDE_Simplified_WildNoise}
Under the assumptions of Corollary~\ref{adp:thm:SignSGD_SDE_Simplified_Insights} but with gradient noise $Z \sim t_{\nu}(0, I_d) $ where $\nu \in \mathbb{Z}^{+}$, the following SDE is a $1$ weak approximation of the discrete update of SignSGD

\vspace{0.2cm}

\begin{align}\label{adp:eq:SignSGD_SDE_Simplified_WildNoise_Insights}
d X_t = - 2 \Xi \left( \Sigma^{-\frac{1}{2}} \nabla f(X_t) \right) dt + \sqrt{\eta} \sqrt{I_d - 4\diag \left( \Xi \left( \Sigma^{-\frac{1}{2}} \nabla f(X_t) \right) \right)^2} d W_t,
\end{align}

\vspace{0.2cm}

where $\Xi(x)$ is defined as $\Xi(x) := x \frac{\Gamma\left(\frac{\nu+1}{2}\right)}{\sqrt{\pi \nu} \Gamma\left(\frac{\nu}{2}\right)}{ }_2 F_1\left(\frac{1}{2}, \frac{\nu+1}{2} ; \frac{3}{2} ;-\frac{x^2}{\nu}\right)$, $\Gamma$ is the gamma function, and ${ }_2 F_1$ is the hypergeometric function. Above, $\Xi$ and the square are applied component-wise.
\end{lemma}
The following corollary gives the Phase~3 dynamics in the infinite-variance case.

\vspace{0.2cm}

\begin{corollary}\label{adp:lemma:SignSGD_dynam_wild_noise_Insights}
Under the assumptions of Lemma~\ref{adp:lemma:SignSGD_SDE_Simplified_WildNoise} and $\nu = 2$, the dynamics in Phase 3 is:

\vspace{0.2cm}

    \begin{equation} \label{adp:sde:signsgd_ph3_wn_Insights}
            d X_t = - \sqrt{\frac{1}{2}} \Sigma^{-\frac{1}{2}} \nabla f(X_t) dt + \sqrt{\eta} \sqrt{I_d - \frac{1}{2}\diag \left(\Sigma^{-\frac{1}{2}} \nabla f(X_t) \right)^2} d W_t.
        \end{equation}
\end{corollary}

\vspace{0.2cm}

The comparison with the Gaussian Phase~3 dynamics in Eq.~\ref{adp:sde:signsgd_ph3_Insights} is strikingly mild: the drift constants $\sqrt{1/2}$ and $\sqrt{2/\pi}$ differ by only about ten percent, and the diffusion coefficients have the same structure. Thus, the sign map turns an infinite-variance gradient model into a stable dynamics. This supports the empirical picture of \citep{zhang2020adaptive}: adaptive normalization can remain effective in regimes where the corresponding SGD dynamics would be unstable. The preceding loss and stationary-distribution arguments extend to this heavy-tailed setting.

\newpage

\begin{figure}
    \centering
    \subfloat{{\includegraphics[width=0.49\linewidth]{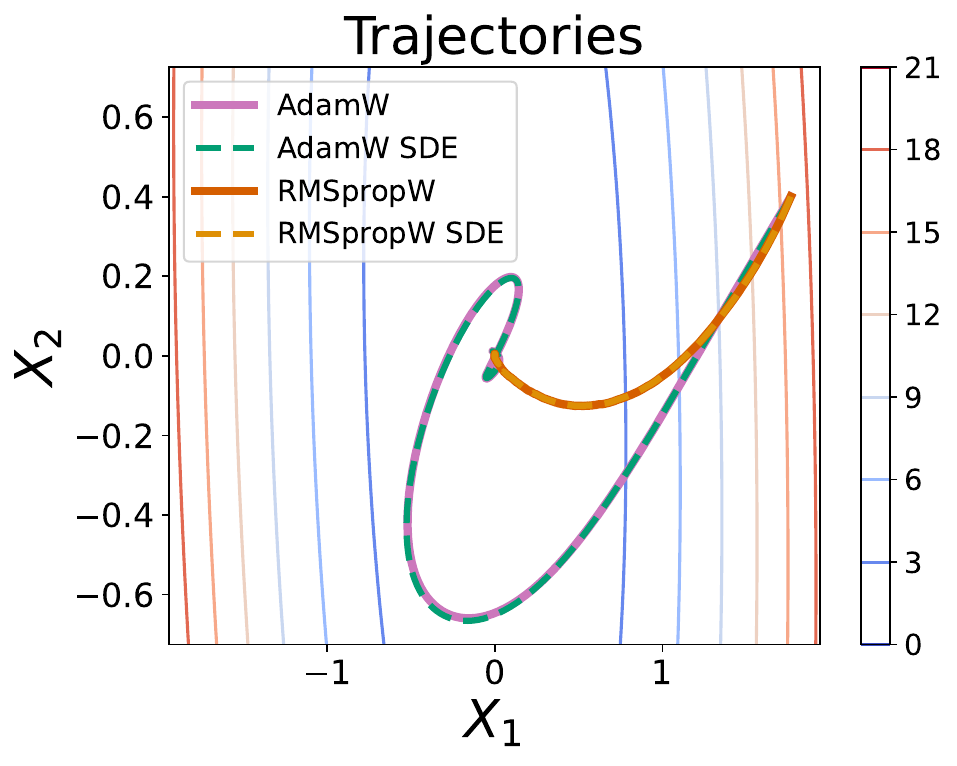} }}%
    \subfloat{{\includegraphics[width=0.49\linewidth]{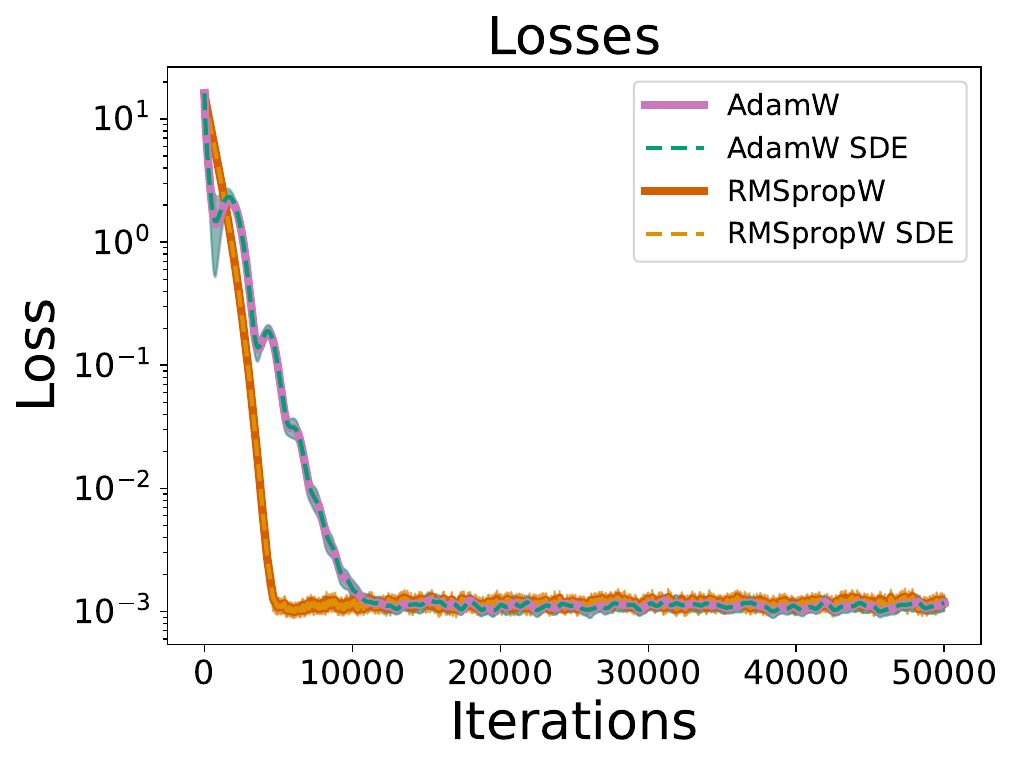} }} \\
    \subfloat{{\includegraphics[width=0.49\linewidth]{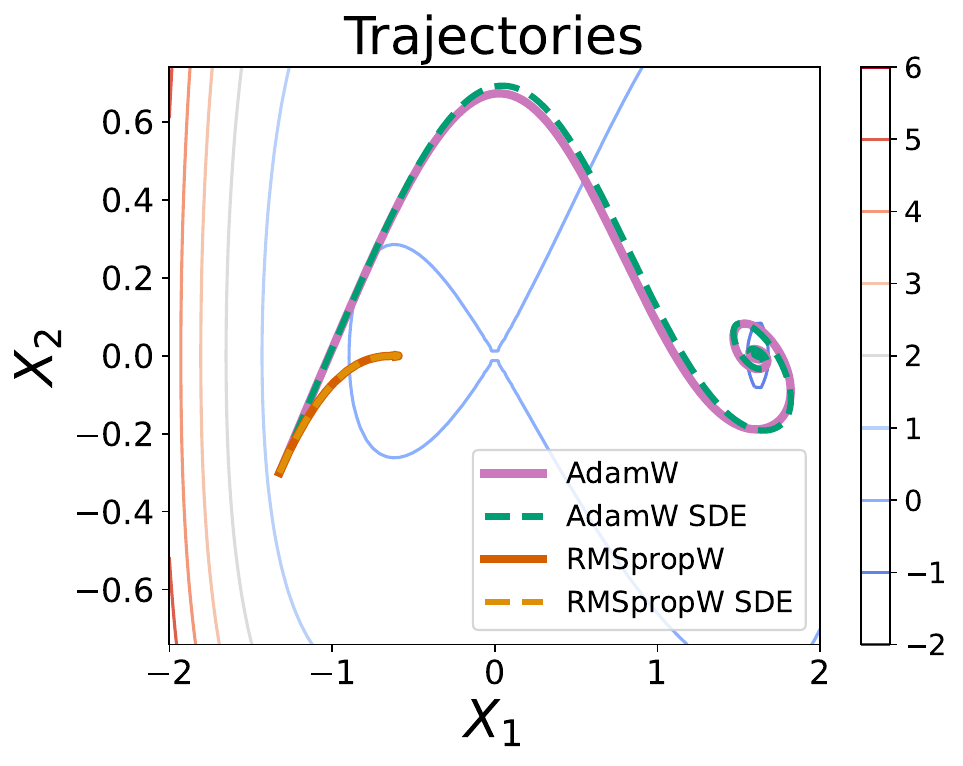} }}%
    \subfloat{{\includegraphics[width=0.49\linewidth]{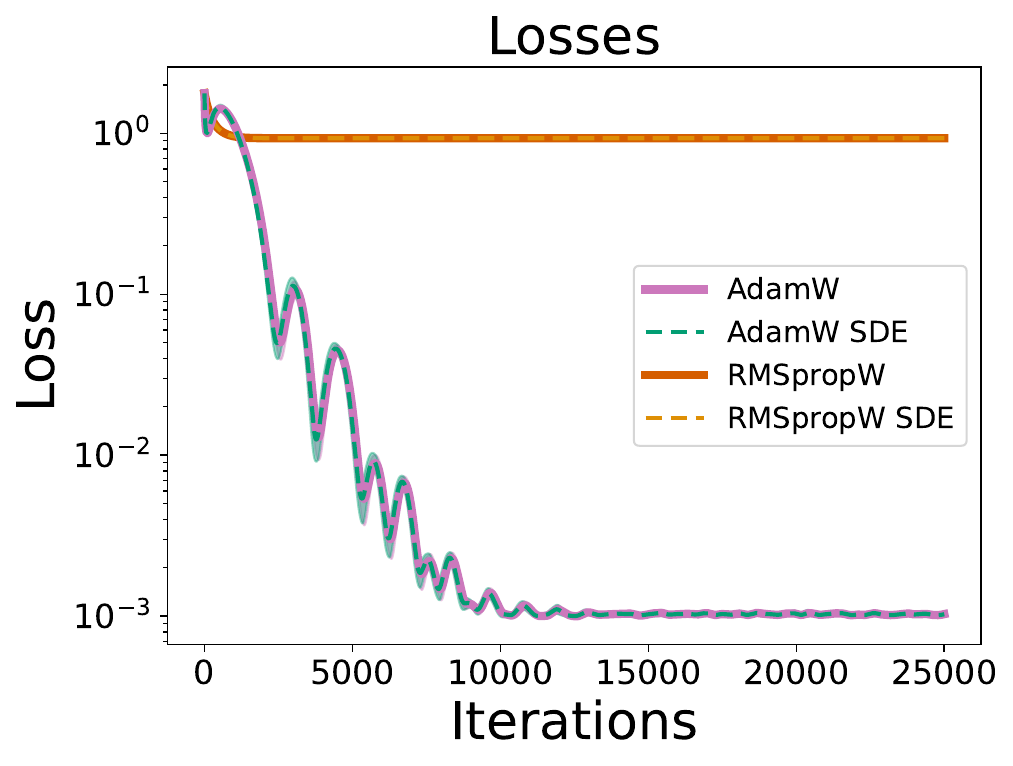} }}%
    \caption{The two images at the top compare the SDEs of AdamW and RMSpropW with the respective optimizers in terms of trajectories and $f(x)$ for a convex quadratic function, while the two images at the bottom provide the same comparison for an embedded saddle. In all cases, we observe good agreement.}
\label{adp:fig:AdamWRMSpropW_SDE_Verification_Quadratic_EmbSaddle}
\end{figure}

\subsection{AdamW SDE}

\paragraph{From sign normalization to adaptive preconditioning.} SignSGD isolates the primitive mechanism that will reappear below: once the update is normalized, the gradient-noise scale enters the effective drift, not only the diffusion. Adam and RMSprop implement a smoother version of the same idea through moving averages and second-moment preconditioning. The next step is therefore to ask what remains of the SignSGD noise trade-off when normalization changes over time and when decoupled weight decay is added. This is where curvature re-enters the story: near a minimizer, the adaptive preconditioner, the noise covariance, and the decoupled regularizer jointly determine the stationary law and the scaling rules. We start from Adam with \textit{decoupled} weight decay, i.e., AdamW:
\begin{align}
\label{adp:eq:AdamW_Discr_Update}
    & v_{k+1} = \beta_2 v_{k} + (1- \beta_2) \left( \nabla f_{\gamma_{k}}(x_{k}) \right)^2, \quad m_{k+1} = \beta_1 m_{k} + (1- \beta_1)  \nabla f_{\gamma_{k}}(x_{k}), \nonumber \\
    & x_{k+1} = x_{k}  - \eta \frac{\hat{m}_{k+1}}{\sqrt{\hat{v}_{k+1}}+\epsilon} -  \eta \theta  x_{k}  , \quad \hat{m}_{k} = \frac{m_{k}}{1 - \beta_1^k}, \quad \hat{v}_{k} = \frac{v_{k}}{1 - \beta_2^k},
\end{align}
which, of course, covers Adam, RMSprop, and RMSpropW depending on the values of $\theta$ and $\beta_1$.

\begin{figure}[H]
    \centering
    \subfloat{{\includegraphics[width=0.49\linewidth]{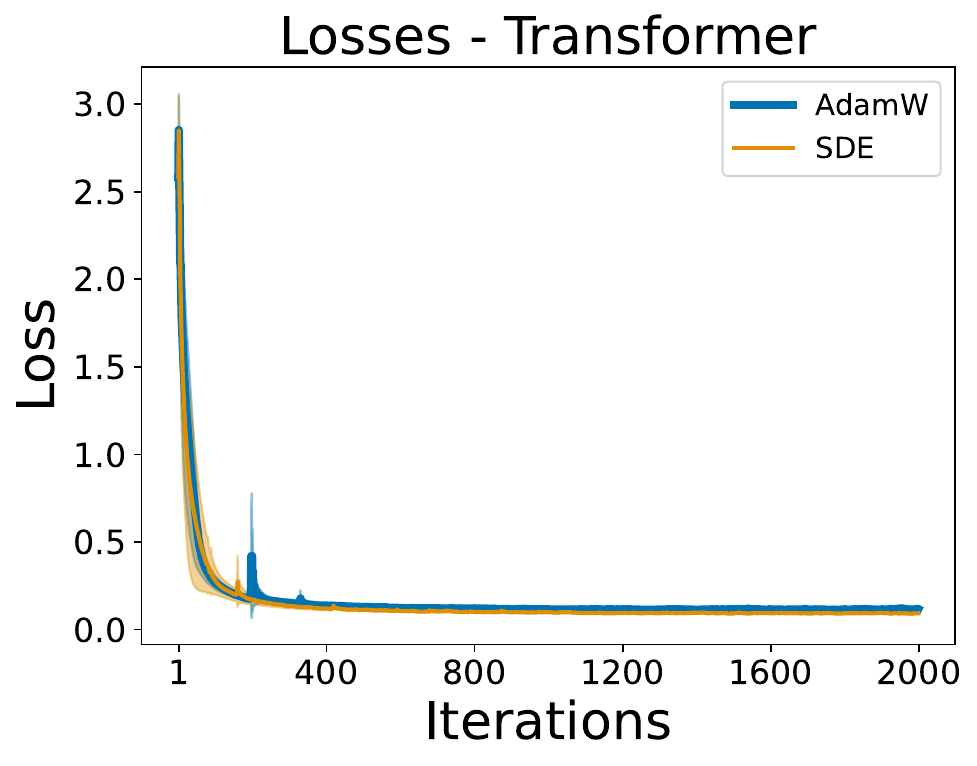} }}%
    \subfloat{{\includegraphics[width=0.49\linewidth]{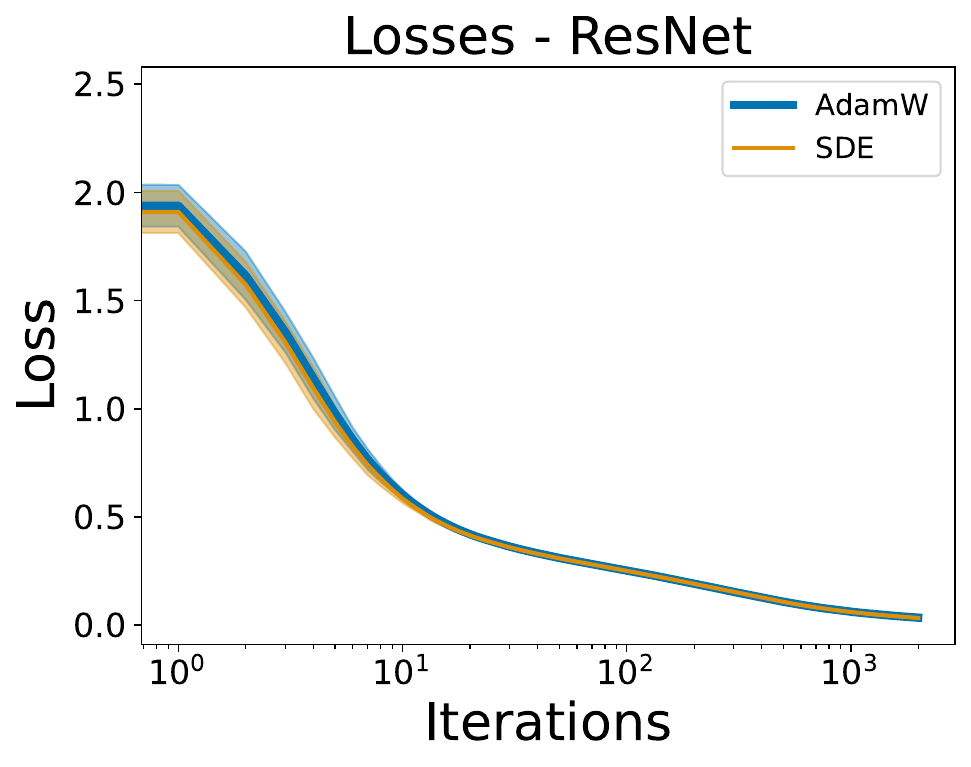} }} \\
    \subfloat{{\includegraphics[width=0.49\linewidth]{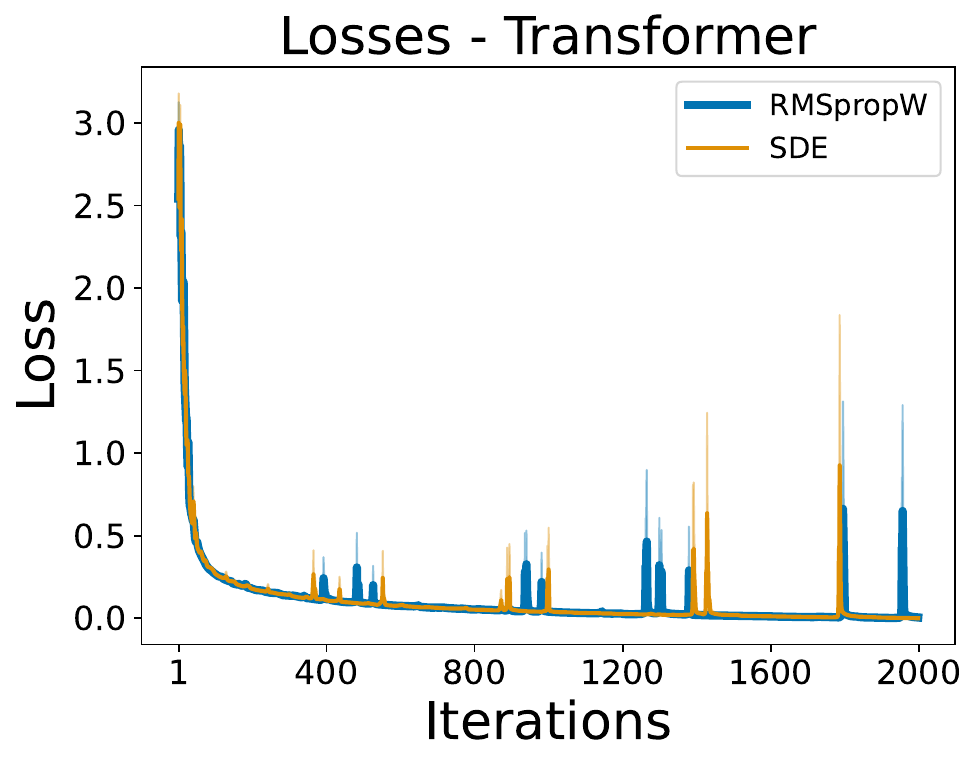} }}%
    \subfloat{{\includegraphics[width=0.49\linewidth]{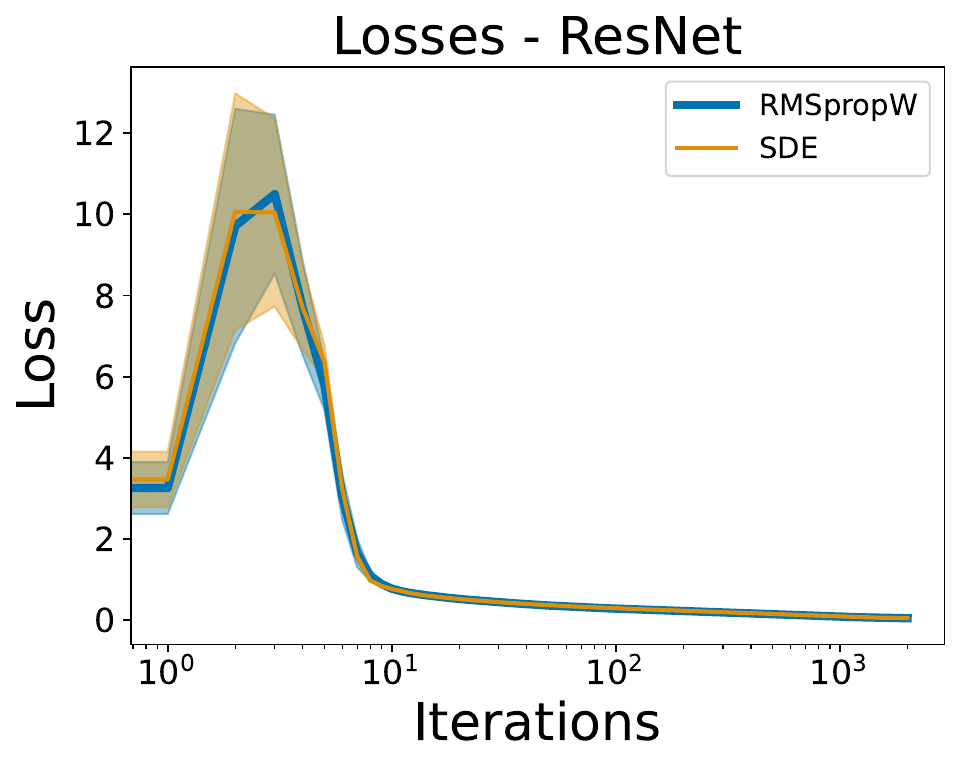} }}
    
    \caption{The two images at the top represent the comparison between AdamW and its SDE in terms of $f(x)$. The two bottom panels do the same for RMSpropW. In each row, the first panel is a Transformer on MNIST and the second a ResNet on CIFAR-10: Our SDEs match the respective optimizers.}\label{adp:fig:AdamW_RMSpropW_SDE_Verification}
\end{figure}

The following result proves the SDE of AdamW, which we validate in Figure~\ref{adp:fig:AdamWRMSpropW_SDE_Verification_Quadratic_EmbSaddle} for two simple landscapes and in Figure~\ref{adp:fig:AdamW_RMSpropW_SDE_Verification} for a Transformer and a ResNet.

\begin{theorem}[Informal Statement of Theorem~\ref{adp:thm:AdamW_SDE}] \label{adp:thm:AdamW_SDE_Insights_Full}
Under sufficient regularity conditions, $\rho_1 = \mathcal{O}(\eta^{-\zeta})$ s.t. $\zeta \in (0,1)$, and $\rho_2 = \mathcal{O}(1)$, the order $1$ weak approximation of AdamW is:
\begin{align}
\label{adp:eq:Adam_SDE_Insights}
    d X_t & =-\frac{\sqrt{\iota_2(t)}}{\iota_1(t)} P_t^{-1} (M_t + \eta \rho_1 \left(\nabla f\left(X_t\right)-M_t\right)) d t - \theta X_t dt \\
    d M_t & =\rho_1\left(\nabla f\left(X_t\right)-M_t\right) d t+\sqrt{\eta} \rho_1 \sqrt{\Sigma\left(X_t\right)} d W_t \\
    d V_t & =\rho_2\left( (\nabla f(X_t))^2+  \diag\left(\Sigma\left(X_t\right)\right)-V_t\right) d t,
\end{align}
where $\beta_i = 1 - \eta \rho_i \sim 1$, $\iota_i(t) = 1 - e^{-\rho_i t}$, $t>t_0$,  and $P_t = \diag{\sqrt{V_t}} + \epsilon \sqrt{\iota_2(t)}I_d$.
\end{theorem}
\vspace{-0.1cm}
$M_t$ and $V_t$ are the exponential moving averages of the gradient and the squared gradient, respectively. $P_t^{-1}$ acts as an adaptive preconditioner, scaling the parameter updates $X_t$ based on the accumulated squared gradients in $ V_t$. While $M_t$ is the momentum term and captures the history of gradients to smooth out the updates, $ \eta \rho_1 \left(\nabla f\left(X_t\right)-M_t\right)$ adjusts $M_t$ towards the current gradient, ensuring responsiveness to recent changes. Finally, $-\theta X_t $ applies regularization by shrinking the parameters.

We highlight that, in contrast to \citet[\textit{Remark~4.3}]{Malladi2022AdamSDE}, which suggests that an SDE for Adam is only viable if $\sigma \gg \lVert \nabla f(x) \rVert$ and $\sigma \sim \frac{1}{\eta}$, our derivation does not require these assumptions. See Remark~\ref{adp:remark:AdamSDE} for a deeper discussion, the implications, and the experimental comparisons.

The following result demonstrates how the asymptotic expected loss of AdamW scales with the noise level. It also introduces the first scaling law for AdamW, proposing an alternative to the one proposed for Adam in \citep{Malladi2022AdamSDE} and extending it to include weight decay scaling. This is the observable-preserving logic introduced in Chapter~\ref{chap:background}: once the SDE identifies which combination of learning rate, batch size, momentum parameters, and weight decay controls the asymptotic loss, a batch-size change can be compensated by preserving that observable. The scaling law below is therefore not an additional heuristic; it is the tuning consequence of the noise-shaping mechanism exposed by the SDE. Unlike the typical approach in the literature (see \citep{jastrzkebski2017three,Malladi2022AdamSDE}), our objective in deriving these rules is not to maintain the dynamics of the optimizers or the SDE unchanged. Instead, our goal is to offer a practical strategy for adjusting hyperparameters (e.g., from $\eta$ to $\Tilde{\eta}$) to retain selected performance metrics or optimizer properties as the batch size increases (e.g., from $B$ to $\Tilde{B}$). See Appendix~\ref{adp:sec:BackgroundApp} for a detailed discussion motivating our approach.

\vspace{0.2cm}

\begin{lemma} 
\label{adp:lemma:HPSR_AdamW_Insights}
If $f$ is $\mu$-strongly convex and $L$-smooth, $\tr(\nabla^2 f(x)) \leq \mathcal{L}_{\tau}$, $X_*=0$, $\Sigma(x)=\sigma^2 I_d$, $(\nabla f(x) )^2 = \mathcal{O}(\eta)$, $\Tilde{\eta} = \kappa \eta$, $\Tilde{B}= B \delta$, $\Tilde{\rho_i} = \alpha_i \rho_i$, and $\Tilde{\theta} = \xi \theta$, AdamW satisfies

\vspace{-0.3cm}

\begin{equation} \label{adp:eq:AdamWLoss_Insights}
    \E[f(X_t) - f(X_*)] \overset{t \rightarrow \infty}{\leq} \frac{\eta \mathcal{L}_\tau \sigma L}{2} \frac{\kappa}{2 \mu \sqrt{B \delta} L + \sigma \xi \theta (L + \mu)}.
\end{equation}

\vspace{-0.3cm}

We derive the novel scaling law by (i) Preserving the upper bound, which requires that $\kappa = \sqrt{\delta}$ and $\xi = \kappa$; (ii) Preserving the relative speed of $M_t$, $V_t$ and $X_t$, which requires that $\Tilde{\beta_i} = 1 - \kappa(1 - \beta_i)$.
\end{lemma}

\begin{figure}[H]
   \centering
    \subfloat{{\includegraphics[width=0.49\linewidth]{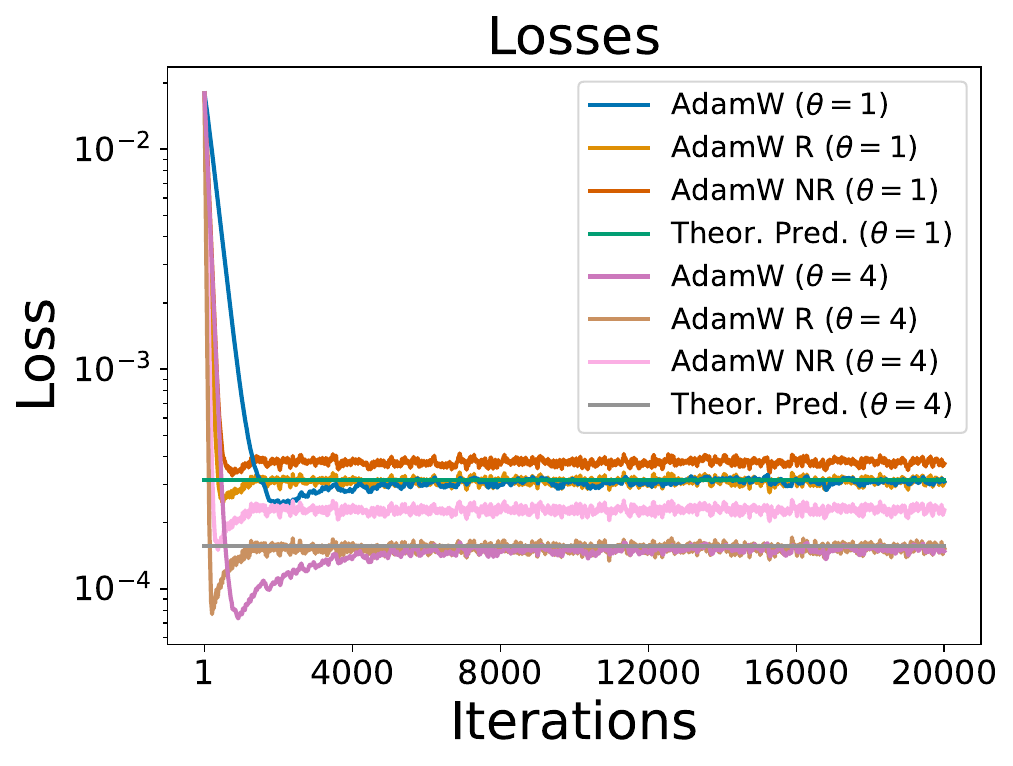} }}%
    \subfloat{{\includegraphics[width=0.49\linewidth]{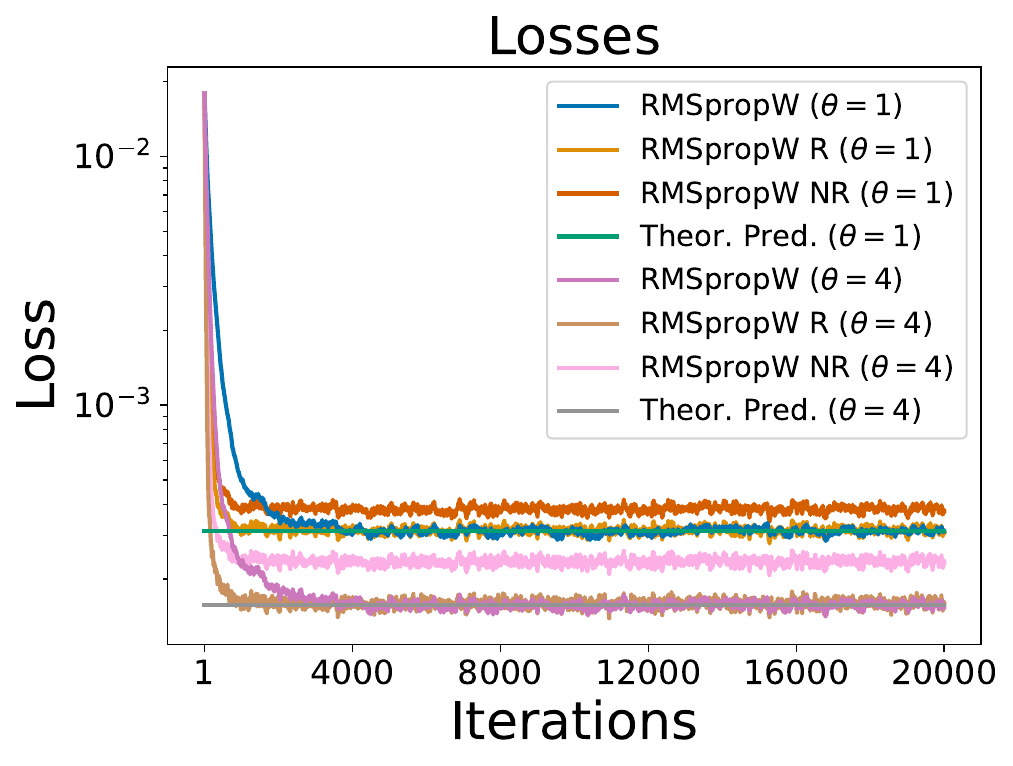} }} \\
    \subfloat{{\includegraphics[width=0.49\linewidth]{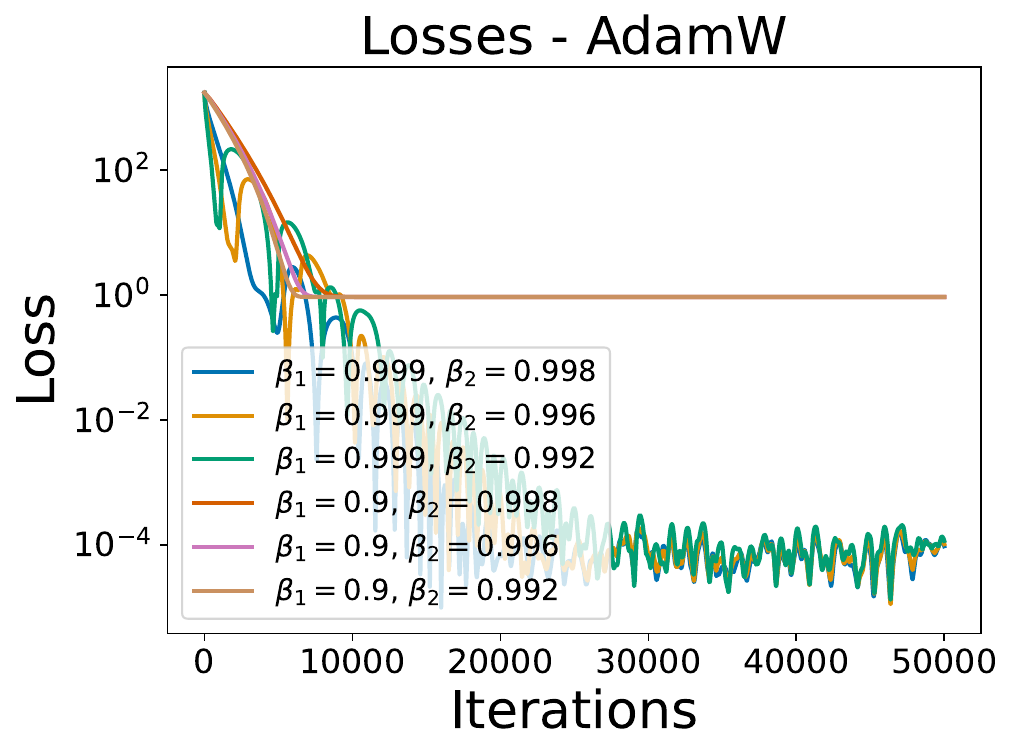} }}%
    \subfloat{{\includegraphics[width=0.49\linewidth]{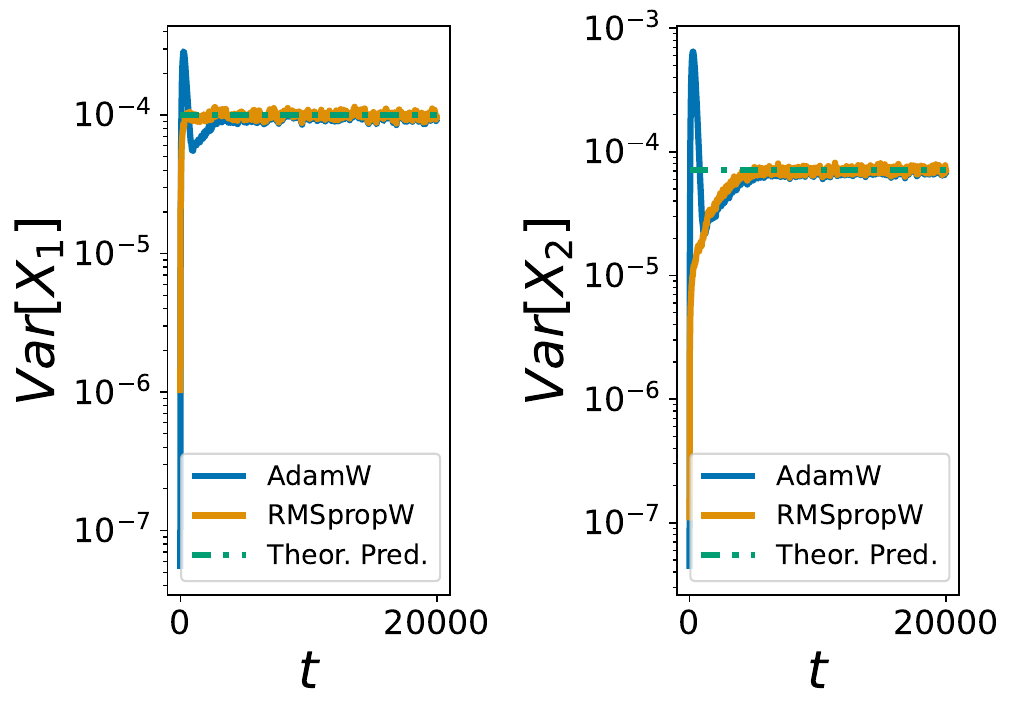} }}%
    \caption{The loss predicted in Lemma~\ref{adp:lemma:HPSR_AdamW_Insights} matches the experimental results on a convex quadratic function. \textit{AdamW} is run with regularization parameter $\theta = 1$. \textit{AdamW R} (AdamW Rescaled) is run as we apply the scaling law with $\kappa=2$. \textit{AdamW NR} (AdamW \textbf{Not} Rescaled) is run as we apply the scaling law with $\kappa=2$ on all hyperparameters but $\theta$, which is left unchanged: Our scaling law holds, and failing to rescale $\theta$ leads the optimizer not to preserve the asymptotic loss level. The same happens for $\theta=4$ (Top-Left); The same for RMSpropW (Top-Right); For AdamW, $\beta_1$ and $\beta_2$ influence which basin attracts the dynamics and how fast the dynamics converges, but not the asymptotic loss level inside the basin (Bottom-Left). For both AdamW and RMSpropW, the variance at convergence predicted in Lemma~\ref{adp:lemma:AdamW_StaDistr_Insights} matches the experimental results (bottom-right).}
\label{adp:fig:AdamW_RMSpropW_ScalingMoments}
\end{figure}

\begin{figure}[H]
    \centering

    \subfloat{{\includegraphics[trim=185 0 0 0,clip,width=0.49\linewidth]{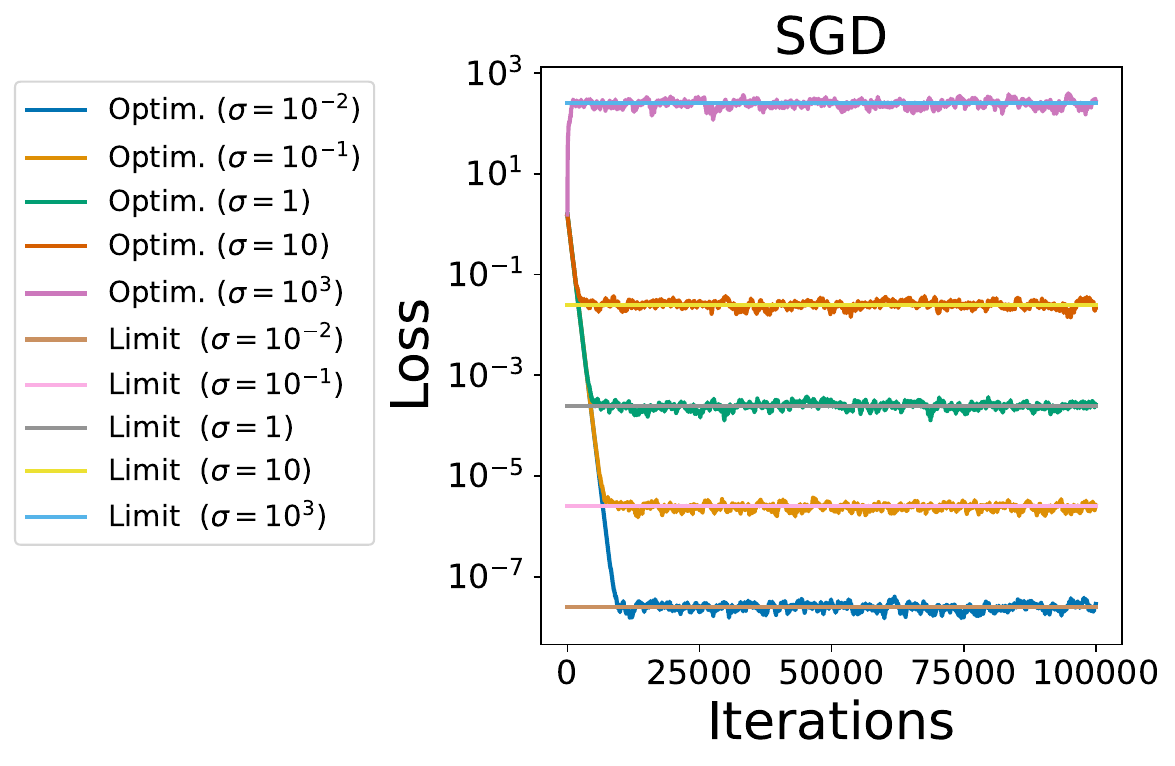}}}%
    \hfill
    \subfloat{{\includegraphics[width=0.49\linewidth]{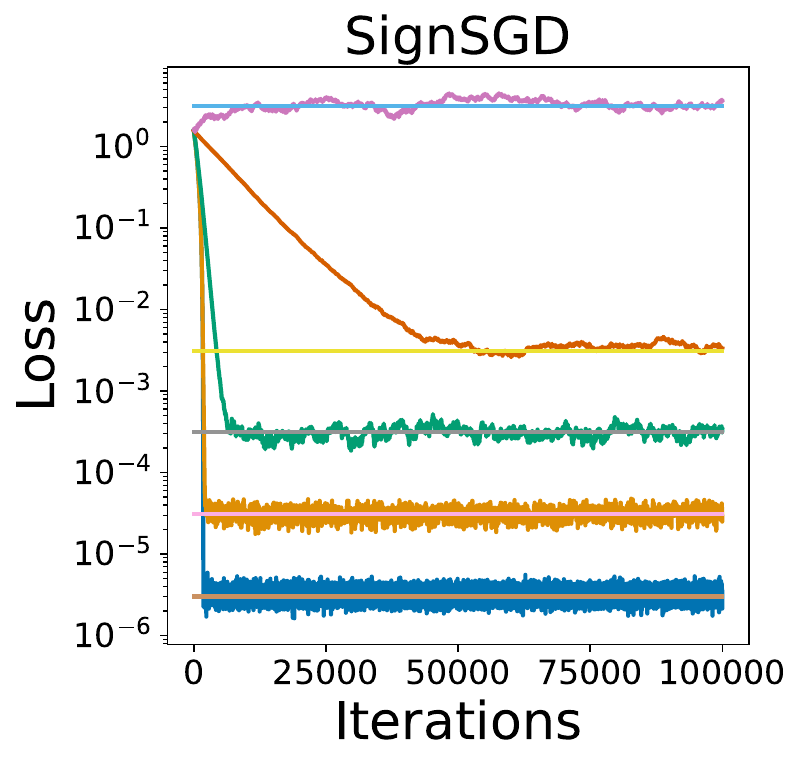}}}\\

    \subfloat{{\includegraphics[width=0.49\linewidth]{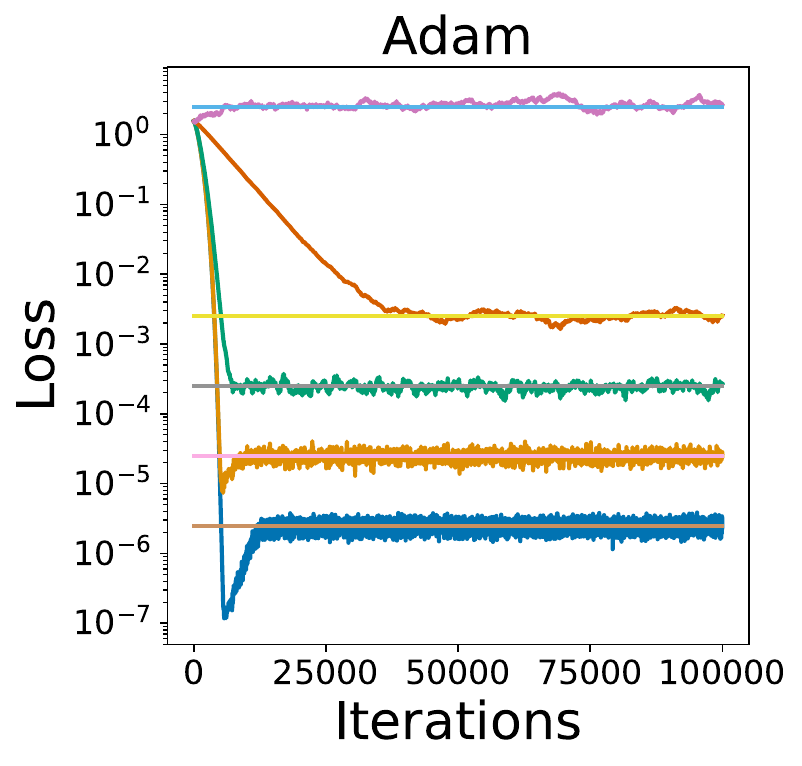}}}%
    \hfill
    \subfloat{{\includegraphics[width=0.49\linewidth]{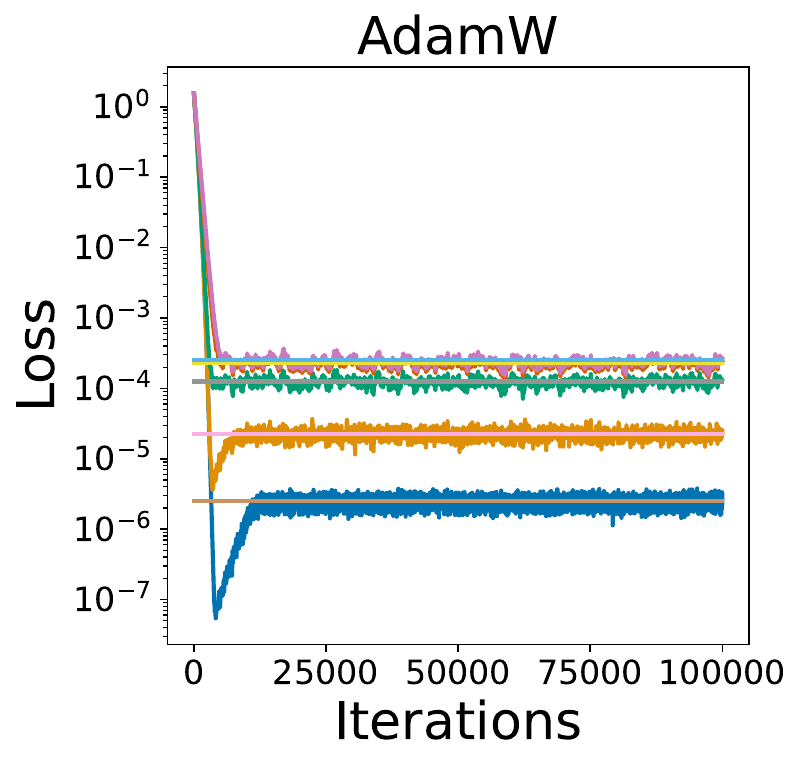}}}\\[-0.15em]

    {\scriptsize
    \setlength{\tabcolsep}{3pt}
    \renewcommand{\arraystretch}{0.95}
    \makebox[\linewidth][c]{%
    \begin{tabular}{@{}ll@{\hspace{1.1em}}ll@{}}
    \textcolor[HTML]{0173B2}{\rule{1.6em}{1.2pt}} & Optim. $(\sigma = 10^{-2})$ & \textcolor[HTML]{CA9161}{\rule{1.6em}{1.2pt}} & Limit $(\sigma = 10^{-2})$ \\
    \textcolor[HTML]{DE8F05}{\rule{1.6em}{1.2pt}} & Optim. $(\sigma = 10^{-1})$ & \textcolor[HTML]{FBAFE4}{\rule{1.6em}{1.2pt}} & Limit $(\sigma = 10^{-1})$ \\
    \textcolor[HTML]{029E73}{\rule{1.6em}{1.2pt}} & Optim. $(\sigma = 1)$       & \textcolor[HTML]{949494}{\rule{1.6em}{1.2pt}} & Limit $(\sigma = 1)$ \\
    \textcolor[HTML]{D55E00}{\rule{1.6em}{1.2pt}} & Optim. $(\sigma = 10)$      & \textcolor[HTML]{ECE133}{\rule{1.6em}{1.2pt}} & Limit $(\sigma = 10)$ \\
    \textcolor[HTML]{CC78BC}{\rule{1.6em}{1.2pt}} & Optim. $(\sigma = 10^{3})$  & \textcolor[HTML]{56B4E9}{\rule{1.6em}{1.2pt}} & Limit $(\sigma = 10^{3})$
    \end{tabular}}
    }

    \caption{For SGD (Top-Left), SignSGD (Top-Right), Adam (Bottom-Left), and AdamW (Bottom-Right): For each \textit{optimizer}, we plot the loss value on a convex quadratic and compare its asymptotic value with the \textit{limits} predicted by our theory. As we take $\Sigma = \sigma^2 I_d$, we confirm that the loss of SGD scales quadratically in $\sigma$ (Lemma~\ref{adp:lemma:SGDLoss}), and scales linearly for SignSGD (Lemma~\ref{adp:lemma:SignSGD_dynam_loss_Insights}) and Adam (Lemma~\ref{adp:lemma:HPSR_AdamW_Insights} with $\theta=0$). For AdamW, the maximum asymptotic loss value is bounded in $\sigma$ (Lemma~\ref{adp:lemma:HPSR_AdamW_Insights} with $\theta>0$). In accordance with the experiments, our theory predicts that adaptive methods are more resilient to noise.}
    \label{adp:fig:InfiniteSigma}
\end{figure}

The top-left of Figure~\ref{adp:fig:AdamW_RMSpropW_ScalingMoments} shows the empirical verification of the predicted loss value and scaling law on a convex quadratic function. Consistently with Lemma~\ref{adp:lemma:HPSR_AdamW_Insights}, such a value is bounded w.r.t. $\sigma$, meaning that the loss of AdamW does not diverge to infinity even if there is an infinite level of gradient noise: See the bottom-right of Figure~\ref{adp:fig:InfiniteSigma} for an experimental validation. Interestingly, the asymptotic loss value is not influenced by the choice of $\beta_i$: We argue that the choices of $\beta_i$ do not impact the asymptotic level of the loss, but rather drive the selection of the basin and speed at which AdamW converges to it --- The bottom-left of Figure~\ref{adp:fig:AdamW_RMSpropW_ScalingMoments} exemplifies this on a simple non-convex landscape.  Finally, we observe that the scaling law informally derived in \citet{Malladi2022AdamSDE} prescribes $\Tilde{\beta_i} = 1 - \kappa^2(1 - \beta_i)$: This can be recovered by preserving other quantities. While there is no reason to prefer one over the other a priori, our analysis on LLMs in Appendix~\ref{adp:sec:wd_batch} shows that our rescaling might be preferable in practice.

Interestingly, the fact that the weight decay is \textit{decoupled} is key to determining the dependence of the asymptotic loss of AdamW w.r.t. the noise level $\sigma$. While the asymptotic loss of AdamW is upper-bounded in $\sigma$, the same does not hold if we use Adam on the $L^2$-regularized loss $f(x) + \frac{\theta\lVert x\rVert_2^2}{2}$. Under the same assumptions as Lemma~\ref{adp:lemma:HPSR_AdamW_Insights}, the dynamics of Adam on $f(x) + \frac{\theta\lVert x\rVert_2^2}{2}$ implies that
\begin{equation}
    \E[f(X_t) - f(X_*)] \overset{t \rightarrow \infty}{\leq} \frac{\eta \mathcal{L}_\tau \sigma }{2} \frac{L}{2 \mu L + \theta (L + \mu)},
\end{equation}
meaning that the asymptotic loss level grows linearly in $\sigma$: See Figure~\ref{adp:fig:AdamL2_SigmaInfinite} for empirical validation.

\newpage

We conclude this section with the stationary distribution of AdamW around a minimum, which we empirically validate on the bottom-right of Figure~\ref{adp:fig:AdamW_RMSpropW_ScalingMoments}.

\begin{lemma} \label{adp:lemma:AdamW_StaDistr_Insights}
If $\Sigma(x)=\Sigma$, the stationary distribution of AdamW is

\begin{equation*}
\left(\E [X_\infty], Cov[X_\infty]\right)=\left(0, \frac{\eta}{2} \left(  I_d + \theta  H^{-1}\Sigma^{\frac{1}{2}} \right)^{-1} H^{-1} \Sigma^{\frac{1}{2}}  \right).
\end{equation*}
\end{lemma}

\paragraph{RMSpropW.} We derived the analogous results for RMSprop(W) and we reported them in Appendix~\ref{adp:sec:RMSpropW}: importantly, we validate the SDE in Figure~\ref{adp:fig:AdamWRMSpropW_SDE_Verification_Quadratic_EmbSaddle} for two simple landscapes and in Figure~\ref{adp:fig:AdamW_RMSpropW_SDE_Verification} for a Transformer and a ResNet. The results regarding the asymptotic loss level and stationary distributions are validated in the top-right and bottom-right of Figure~\ref{adp:fig:AdamW_RMSpropW_ScalingMoments} for a convex quadratic function.

\paragraph{Takeaway.} For both SignSGD and Adam, the asymptotic loss value and covariance of the iterates scale linearly with the noise scale $\Sigma^{\frac{1}{2}}$. For AdamW, the picture is more intricate: the interaction between curvature, noise, and decoupled regularization implies that these two quantities are upper-bounded in $\Sigma^{\frac{1}{2}}$, so increasing $\Sigma$ to infinity does not make them explode. Thus, \textit{decoupled} weight decay plays a crucial stabilization role at high noise levels near the minimizer; Figure~\ref{adp:fig:InfiniteSigma} compares this behavior across optimizers. Finally, the parameters $\beta_i$ mainly affect basin selection and the speed of convergence to the asymptotic loss value, rather than the value itself.

\vspace{-0.2cm}

\section{Experiments: SDE validations}

\vspace{-0.2cm}

The experiments in this chapter validate two different uses of the SDEs. First, they validate the SDEs as faithful continuous-time models of the discrete optimizers. Figure~\ref{adp:fig:SignSGD_SDE_Validation} does this for SignSGD, while Figures~\ref{adp:fig:AdamWRMSpropW_SDE_Verification_Quadratic_EmbSaddle} and~\ref{adp:fig:AdamW_RMSpropW_SDE_Verification} do the same for AdamW and RMSpropW. This requires integrating the SDEs with Euler--Maruyama (Algorithm~\ref{app:algo:euler_maruyama}), which is particularly challenging and expensive because full gradients of the neural networks are needed at each iteration.\footnote{Many papers derive SDEs to model optimizers, but most lack validation. Some use toy landscapes, while only \citet{paquette2021sgd, compagnoni2023sde} validate on simple DNNs. See Appendix~\ref{adp:app:RelWorks} for details.} This was the first set of validation experiments on various architectures and datasets: an MLP on the Breast Cancer dataset, a CNN and a Transformer on MNIST, and a ResNet on CIFAR-10. Details are provided in Appendix~\ref{adp:sec:Exper}. Second, the experiments validate the predictions read from the SDEs. Figure~\ref{adp:fig:SignSGD_Results_Validation} checks the SignSGD phase decomposition, loss bounds, stationary moments, and scheduler condition. Figure~\ref{adp:fig:AdamW_RMSpropW_ScalingMoments} checks the AdamW/RMSpropW scaling law and stationary variance, while Figure~\ref{adp:fig:InfiniteSigma} verifies the predicted noise dependence across SGD, SignSGD, Adam, and AdamW. Thus, as in Chapters~\ref{chap:sam} and~\ref{chap:minimax}, the SDE is not the final object of the analysis: it is the object from which testable optimizer-level predictions are extracted.

\section{Conclusion}

This chapter studied how mini-batch noise interacts with adaptivity. We derived the first formal SDE for SignSGD, enabling us to show that its dynamics traverse three distinct phases. We characterize how the ``signal-to-noise'' ratio drives the dynamics of the loss in each of these phases, and we derive the asymptotic value of the loss function, as well as the stationary distribution. Regarding the role of noise, we draw a straightforward comparison with SGD. For SignSGD, the noise scale $\Sigma^{\frac{1}{2}}$ has an inverse linear effect on the convergence speed of the loss and the iterates. However, it linearly affects the asymptotic expected loss and the asymptotic variance of the iterates. In contrast, for SGD, noise does not influence the convergence speed but has a quadratic impact on the loss level and variance. We also examine the scenario where the noise has infinite variance and demonstrate the resilience of SignSGD, showing that its performance is only marginally affected. Finally, we generalize the analysis to include AdamW and RMSpropW. Specifically, we leverage our novel SDEs to derive the asymptotic value of the loss function, their stationary distribution on a convex quadratic, and a novel scaling law for hyperparameters, including weight decay. The key insight is that, similarly to SignSGD, the loss level and covariance matrix of the iterates of Adam and RMSprop scale linearly in the noise level $\Sigma^{\frac{1}{2}}$. For AdamW and RMSpropW, the complex interaction of noise, curvature, and regularization implies that these two quantities are bounded in terms of $\Sigma^{\frac{1}{2}}$, showing that \textit{decoupled} weight decay plays a crucial stabilization role at high noise levels near the minimizer. Interestingly, the SDEs for Adam and RMSprop are a straightforward corollary of our general results and were derived under weaker assumptions than the literature. Finally, we thoroughly validate all our theoretical results: We compare the dynamics of the various optimizers with the respective SDEs and find good agreement on simple landscapes and DNNs. For Adam and RMSprop, our SDEs track them more faithfully than those derived in \citep{Malladi2022AdamSDE}.

Together, these results make the Part~\ref{part:adaptivity} theme concrete. Adaptivity changes how noise enters the effective motion of the optimizer. This explains why adaptive methods may be slower under large noise while still reaching more favorable high-noise loss floors. The next chapter keeps this viewpoint but changes the source of stochasticity. Instead of mini-batch noise generated by sampling the data, the dominant noise is imposed externally by differential privacy. The question then becomes whether the same normalization mechanism that stabilizes SignSGD, Adam, and RMSprop also improves the privacy-utility trade-off when the noise scale is dictated by a privacy budget.


\chapter[Differential Privacy: Adaptive Methods in High-Privacy Regimes]{Differential Privacy: Adaptive Methods in High-Privacy Regimes}
\label{chap:dp}

\noindent\hfill
\begin{minipage}{0.84\textwidth}
\small\itshape \setlength{\parskip}{0.45em}

\textnormal{\textbf{Me as I write this chapter:}} ``I do not remember exactly how this project started.''

\textnormal{\textbf{Still me:}} ``Well... I guess even the origin story is private.''

\end{minipage}

\vspace{1.25em}


Differential privacy (DP) has become a core requirement in machine learning settings where training data are sensitive, from healthcare to conversational systems. Even the disclosure of a single training example can have serious consequences. This practical pressure is increasingly reflected in legislation and policy. In the United States, \emph{Executive Order 14110 of October 30, 2023}, while in force, required companies developing potential dual-use foundation models to provide specified safety and security information, including red-team results, and explicitly placed differential privacy among the privacy-enhancing technologies relevant to AI; it was later revoked by \emph{Executive Order 14148 of January 20, 2025} \citep{biden_eo,eo14148}. Additionally, the NIST, a U.S. federal agency, finalized SP~800-226, \emph{Guidelines for Evaluating Differential Privacy Guarantees}, in March~2025 \citep{nist_sp800226_final} and included ``privacy-enhanced'' as a key dimension in its AI Risk Management Framework (RMF~1.0) \citep{nist_rmf}. In Europe, the \emph{EU AI Act} sets binding obligations for high-risk systems \citep{eu_ai_act}, while ENISA recommends integrating data protection into AI development \citep{enisa_ai}.

The same shift is visible in the public disclosures of frontier AI laboratories. OpenAI applies calibrated DP noise in OpenAI Signals to release aggregate statistics over ChatGPT messages with message-level $(\varepsilon,\delta)$-DP guarantees, and publicly advertises privacy-engineering work on deployable DP, secure aggregation, federated learning, and robustness against membership-inference, inversion, and memorization leaks at OpenAI scale \citep{openai_signals_readme,openai_privacy_engineering}. Google DeepMind released VaultGemma, a 1B-parameter Gemma-family language model trained from scratch with sequence-level DP guarantees ($\varepsilon \leq 2.0$, $\delta \leq 1.1\times 10^{-10}$); Google also reports that all Gboard next-word-prediction neural language models trained on user data use federated learning with formal DP guarantees, with DP required for future such launches; Google researchers have also studied user-level DP fine-tuning and DP chatbot-usage analytics \citep{sinha2025vaultgemma,deepmind_vaultgemma,google_gboard_private_training,xu2023gboard,google_llm_user_dp,liu2025urania}. Meta has released ViP, a DP foundation model for computer vision trained with DP-SGD at $\varepsilon=8$, and has evaluated federated learning with DP for mobile-device training; Microsoft Research reports feasible DP-SGD fine-tuning of very large language models such as GPT-3; and Amazon Science has published GPT-scale DP training work, DP decoding for LLMs, and fastDP tooling for PyTorch \citep{yu2024vip,meta_fldp_2022,yu2022dp_finetuning_lms,microsoft_dp_llm_talk,amazon_dp_gpt_scale,amazon_dp_decoding,amazon_fastdp}.

This evidence should not be overstated: it does not show that every frontier-scale flagship model is trained end-to-end with DP. Public Llama~3 materials, for instance, emphasize privacy review and removal of data sources likely to contain large volumes of personal information rather than DP, and Anthropic's Clio explicitly notes that rich textual outputs make formal guarantees such as DP difficult, relying instead on layered empirical privacy controls \citep{meta_llama3_responsible,tamkin2024clio}. The narrower but well-supported claim is therefore that DP \citep{Dwork2006} has become the de facto standard for explicit, parameterized confidentiality guarantees in stochastic optimization and adjacent ML analytics pipelines, especially when the protected unit is an example, message, sequence, or user \citep{sinha2025vaultgemma}.

The standard training mechanism---per-example gradient clipping followed by calibrated Gaussian noise injection---protects individual examples but also changes the optimizer's dynamics. Private training therefore depends simultaneously on batch-sampling noise, clipping bias, and privacy noise. This makes DP a natural chapter in a thesis about noise shaping: the noise is not merely produced by the stochastic optimizer, but is imposed externally by a privacy budget and then transformed by the update rule. This chapter closes Part~\ref{part:adaptivity} by returning to the adaptive mechanism of Chapter~\ref{chap:adaptive} under this new constraint. In SignSGD and AdamW, adaptivity changed the way stochastic-gradient noise impacted the dynamics. In DP training, the dominant noise scale is imposed externally by the privacy budget~$\varepsilon$. The SDE question is how this adaptivity changes the way the exogenous privacy noise affects drift, diffusion, utility, and tuning.

We derive SDEs for DP-SGD and DP-SignSGD and use them to characterize their privacy-utility trade-offs. The analysis separates two regimes. With fixed hyperparameters, DP-SGD converges at a speed independent of~$\varepsilon$ but pays a $\bigo(1/\varepsilon^2)$ utility cost, whereas DP-SignSGD converges at a speed linear in~$\varepsilon$ and pays only $\bigo(1/\varepsilon)$ in the regimes studied. With best-tuned hyperparameters, the two methods achieve comparable asymptotic order, but the optimal learning rate of DP-SGD scales linearly with~$\varepsilon$, while that of DP-SignSGD is essentially $\varepsilon$-independent. Experiments on quadratic and real-world text tasks support the theory and show that the qualitative conclusions extend empirically to DP-Adam.

\begin{guidingbox}
\textbf{Question.} How does privacy noise alter utility, tuning, and optimizer choice in differentially private training?

\textbf{Answer.} Privacy noise provides a clean test case for the interaction between adaptivity and externally imposed stochasticity. The SDEs show that DP-SGD absorbs this noise mainly as a variance-driven utility cost, whereas DP-SignSGD transforms it through normalization: privacy noise slows the dynamics, but leads to a milder degradation of the loss in high-privacy regimes. This also changes tuning: DP-SGD requires a privacy-dependent learning rate, while sign-based adaptive methods have much more transferable hyperparameters.

\textbf{Reader payoff.} The chapter explains why adaptive private methods can be preferable when privacy requirements become stricter. The reader sees that adaptivity changes how externally imposed privacy noise affects utility and how much retuning is needed when $\varepsilon$ changes.
\end{guidingbox}

\paperbasedon{Monzio Compagnoni et al., \textit{Adaptive Methods Are Preferable in High-Privacy Settings: An SDE Perspective} (ICLR 2026)}{Appendix~\ref{app:dp}}


\section{Introduction}

This chapter studies differential privacy as a controlled high-noise setting for the adaptivity mechanism developed in Chapter~\ref{chap:adaptive}. In private training, the dominant noise scale is not only a byproduct of mini-batch sampling: it is imposed externally by the privacy budget~$\varepsilon$ and enters together with per-example clipping. Thus, DP provides a particularly interesting test case for the thesis viewpoint: the same privacy-induced noise is seen by different optimizers, and the question is how adaptive and non-adaptive updates transform it.

A central open question is how differential privacy noise influences optimization dynamics, and in particular, how it interacts with adaptivity and batch noise. We revisit this problem through the SDE lens introduced in Chapter~\ref{chap:background} to uncover a key and previously overlooked phenomenon: \emph{DP noise affects adaptive and non-adaptive methods in structurally distinct ways}. We focus on two fundamental DP optimizers: DP-SGD \citep{Abadi2016} and DP-SignSGD. The former serves as the baseline for DP optimization; although the latter is not widely used in practice, it is substantially simpler to analyze than the popular DP optimizer DP-Adam~\citep{gylberth2017dpalgorithms, zhou2020privateadaptive, li2021large, mckenna2025scalinglawsdp}. Relying on SignSGD as a proxy for Adam is standard in prior work \citep{compagnoni2025adaptive, balles2018dissecting, zou2021understanding, peng2025simpleconvergenceproofadam, li2025optimizationgeneralizationtwolayertransformers}, and this motivates our focus on DP-SignSGD for the theoretical development.
Under standard assumptions and with per-example clipping, the analysis isolates how the privacy budget~$\varepsilon$, which governs the overall level of privacy, influences the dynamics.

In practice, private training is usually performed across a range of privacy budgets~$\varepsilon$, and for each value one searches for the best-performing hyperparameters. A change in~$\varepsilon$ can therefore arise either from this exploratory sweep or from stricter external privacy requirements, as motivated above. To capture these two possibilities, we study two complementary protocols. \textbf{Protocol A (fixed hyperparameters):} To examine the situation when re-tuning is not feasible, e.g., due to low computational budget, we first fix a privacy budget~$\varepsilon$ and find the optimal configuration $(\eta, C, B, \dots)$ via grid search. Then, we analyze how performance changes if training is repeated under different~$\varepsilon$, without adjusting hyperparameters, thereby isolating the impact of~$\varepsilon$ on performance. \textbf{Protocol B (best-tuned per $\varepsilon$):} When re-tuning is allowed, we search the optimal hyperparameters for each~$\varepsilon$, thereby isolating the \emph{intrinsic scaling of the optimal learning rates with respect to~$\varepsilon$}.

\paragraph{What this chapter does.} The chapter follows the derive--read--test pattern of the previous chapters. First, it derives SDE models for DP-SGD and DP-SignSGD under per-example clipping, using them to expose how privacy noise interacts with adaptivity and batch noise. Under Protocol~A, the bounds we derive show that DP-SGD converges at a speed independent of~$\varepsilon$ but incurs a privacy-utility trade-off of order $\bigo\left(\nicefrac{1}{\varepsilon^2}\right)$, whereas DP-SignSGD converges at a speed proportional to~$\varepsilon$ and incurs a milder $\bigo\left(\nicefrac{1}{\varepsilon}\right)$ trade-off in high-privacy regimes, i.e. $\varepsilon \rightarrow 0$. Additionally, when batch noise is sufficiently large, the bounds favor DP-SignSGD; when batch noise is smaller, there is a threshold~$\varepsilon^\star$ below which the analysis favors DP-SignSGD and above which DP-SGD has better predicted performance.

Under Protocol~B, the analysis derives the optimal learning-rate scalings. The optimal learning rate of DP-SGD scales as $\eta^\star \propto \varepsilon$, while that of DP-SignSGD is essentially $\varepsilon$-independent. With this tuning, the two methods reach theoretically comparable asymptotic performance, including at very small~$\varepsilon$. Finally, the experiments validate the theoretical predictions on real-world tasks and show that the qualitative insights extend from training to \emph{test} loss and from DP-SignSGD to DP-Adam.

In summary, these results refine the privacy-utility landscape, which has not yet yielded a definitive answer on which of DP-SGD or DP-Adam/DP-SignSGD performs best, and in what regimes. Under Protocol~A, the bounds make adaptivity advantageous in stricter privacy regimes: DP-SignSGD converges more slowly but achieves better predicted utility when $\varepsilon$ is small or batch noise is large, whereas DP-SGD converges faster but suffers sharper degradation. Under Protocol~B, both methods achieve comparable asymptotic performance; however, adaptive methods can be more practical, as their optimal learning rate is essentially $\varepsilon$-independent in the model, allowing it to transfer across privacy levels with little or no re-tuning. This matters not only for computational cost but also for privacy, since each hyperparameter search consumes additional budget~\citep{papernot2021hyperparameter}. In contrast, DP-SGD requires an $\varepsilon$-dependent learning rate tuned \emph{ad hoc}, making it brittle if the sweep grid misses the ``right'' value. Intuitively, adaptive methods inherently adjust to the scale of DP noise, whereas non-adaptive methods require explicit tuning of the learning rate to counter the effect of privacy noise.

\section{Background on Differential Privacy}

\vspace{0.3cm}

\paragraph{Differential privacy in optimization.} Differentially private training is most commonly implemented via DP-SGD~\citep{Abadi2016}, which clips per-example gradients to a fixed norm bound to control sensitivity and injects calibrated Gaussian noise into the averaged update. Advanced accounting methods such as the moments accountant~\citep{Abadi2016} and Rényi differential privacy~\citep{mironov2017renyi,wang2019subsampled}, combined with privacy amplification by subsampling~\citep{balle2018privacy,balle2020privacy}, allow practitioners to track the cumulative privacy cost tightly over many updates and have made large-scale private training feasible. A central challenge is that clipping, while essential for privacy, also alters the optimization dynamics: overly aggressive thresholds bias gradients and can stall convergence~\citep{chen2020understanding}, prompting extensive work on how to set or adapt the clipping norm. Approaches include rule-based or data-driven thresholds, such as AdaCliP~\citep{pichapati2019adaclip} and quantile-based adaptive clipping~\citep{andrew2021differentially}, as well as recent analyses that characterize precisely how the clipping constant influences convergence~\citep{koloskova2023revisiting}. Together, these contributions have positioned DP-SGD and its variants as a common backbone for differentially private optimization.

\paragraph{Adaptive DP optimizers.} Adaptive methods such as AdaGrad~\citep{duchi2011adagrad,mcmahan2010adagrad}, RMSprop~\citep{hinton2012rmsprop}, and Adam~\citep{kingma2014adam} generally outperform non-adaptive SGD in non-private training. However, under DP constraints, this performance \textit{gap} $(i)$ narrows considerably~\citep{zhou2020privateadaptive,li2022dpinformation} and $(ii)$ essentially vanishes when both optimizers are carefully tuned, as observed for large-scale LLM fine-tuning in \citet[App.~S]{li2021large}. Consistent with non-DP training, non-adaptive methods are sometimes still preferred in vision tasks~\citep{de2022unlockingdp}.  Therefore, which of DP-SGD and DP-Adam should be used remains an open question. Under assumptions that include a bounded and/or convex domain, bounded gradient norm, bounded gradient noise, convexity of the loss, and possibly without performing clipping of the per-sample gradients, several strategies have been theoretically and empirically explored to mitigate the drop in performance of adaptive methods in DP. These include bias-corrected DP-Adam variants~\citep{tang2023dpadambca,tang2023dpadambcb}, the use of non-sensitive auxiliary data~\citep{asi2021privateadaptive}, and scale-then-privatize techniques that exploit adaptivity before noise injection~\citep{li2023stp,ganesh2025}. A recent related work by \citet{jin2025noisy} studies Noisy SignSGD: Conceptually, they investigate how the sign compressor amplifies privacy, and argue that the sign operator itself provides privacy amplification beyond the Gaussian mechanism. Their analysis establishes convergence guarantees in the distributed learning setting while relying on \emph{bounded gradient norms and bounded variance} assumptions, thereby avoiding the need for clipping and explicitly leaving its study to future work.

We view these contributions as providing valuable theoretical and empirical advances in the design of adaptive private optimizers, clarifying many important aspects of their behavior and attempting to restore the aforementioned performance \textit{gap}. Yet, the fundamental question of \emph{which privacy regimes are most favorable to adaptivity} remains largely unanswered, and addressing it could explain at least one aspect of the nature of this \textit{gap}. The analysis in this chapter addresses this \textit{open question} by studying \emph{why and when adaptivity matters} under DP noise, identifying regimes where adaptive methods are favored by the analysis and regimes where they match non-adaptive ones. Crucially, it incorporates \emph{per-example clipping}, a central element of DP-SGD, and a heavy-tailed batch noise model that captures unbounded variance.

\section{Preliminaries}\label{dp:sec:prelim}

\paragraph{General Setup and Noise Assumptions.} We model the loss function with a differentiable function $f:\R^d\to\R$ with global minimum $f^* = 0$. This is not restrictive, as one can always consider the suboptimality $f(x)-f^*$ and rename it as $f$. Regarding noise assumptions, recent literature commonly assumes that the stochastic gradient of the loss function on a mini-batch $\gamma$ of size $B\geq 1$ can be decomposed as $\nabla f_{\gamma}(x) = \nabla f(x) + Z_\gamma$ where batch noise  $Z_\gamma$ is modeled with a Gaussian \citep{ahn2012bayesian, chen2014stochastic, mandt2016variational, mandt2017stochastic, zhu2019anisotropic, jastrzkebski2017three, wu2020noisy, Xie2021}, often with constant covariance matrix \citep{li2017stochastic,mertikopoulos2018convergence,raginsky2012continuous,zhu2019anisotropic,mandt2016variational,ahn2012bayesian,jastrzkebski2017three}. In this chapter, we refine the standard noise assumption to distinguish the two regimes induced by per-example clipping in DP training. In this setting, each mini-batch contains a mix of \emph{clipped} and \emph{unclipped} example-level gradients. For \emph{unclipped} examples, we follow the usual literature and model the batch-averaged noise as Gaussian, e.g., $Z_\gamma \sim (\sigma_\gamma/\sqrt{B}) \mathcal{N}(0, I_d)$. To capture the heavy-tailed gradient noise observed at the per-example level ($B=1$), we model $Z_{\gamma}(x)\sim \sigma_\gamma\, t_\nu(0,I_d)$, a Student-$t$ with $\nu$ degrees of freedom (recovering the Gaussian case as $\nu\to\infty$). See Assumption~\ref{dp:ass:Noise} and Remark~\ref{dp:rem:noise} for more details. Finally, we use the following approximation, formally derived in Lemma~\ref{dp:cor:gradapprox}: $    \E\left[\frac{\nabla f_\gamma(x)}{\lVert \nabla f_\gamma(x) \rVert}\right] \approx \frac{\nabla f(x)}{\sigma_\gamma \sqrt{d}}$. The approximation is valid under two assumptions: $i)$ The parameter dimension $d$ is sufficiently large ($d= \Omega(10^4)$), consistent with modern deep learning models that often reach billions of trainable parameters; $ii)$ The signal-to-noise ratio satisfies $\frac{\lVert \nabla f(x)\rVert_2^2}{2\sigma_\gamma^2} \ll d$: This condition has been thoroughly empirically studied by \citet{Malladi2022AdamSDE} (Appendix~G), who observed that across multiple tasks and architectures the ratio $\frac{\lVert \nabla f(x)\rVert_2^2}{2\sigma_\gamma^2}$ never exceeds $\mathcal{O}(10^2)$, well below typical values of $d$. See Remark~\ref{dp:remark:SNR} for more details, including experimental validations. We highlight that our experiments confirm that the insights derived from our theoretical results carry over to real-world tasks. Importantly, while our theory is developed for DP-SignSGD, we further validate that the same insights hold empirically for DP-Adam, showing that our insights extend directly to this widely used private optimizer, and also transfer from training to test loss. This supports the practical relevance of the assumptions and the stability of the qualitative conclusions across the tested settings.

\paragraph{Differential Privacy.} We recall the DP definitions needed for the private optimizer updates. We adopt the $(\varepsilon,\delta)$-DP framework \citep{Dwork2006}.

\begin{definition}
    A random mechanism $\mathcal{M}: \mathcal{D}\to\mathcal{R}$ is said to be $(\varepsilon,\delta)$-differentially private if for any two adjacent datasets $d,d'\in\mathcal{D}$ (i.e., they differ in 1 sample) and for any subset of outputs $S\subseteq \mathcal{R}$ it holds that $\Prob\left[\mathcal{M}(d)\in S\right]\le e^\varepsilon \Prob\left[\mathcal{M}(d')\in S\right]+\delta$.
\end{definition}

In this chapter, we consider example-level differential privacy applied by a central trusted aggregator. We implement this using the sub-sampled Gaussian mechanism \citep{Dwork2014, Mironov2019rdp} to perturb the SGD updates: At each iteration, a random mini-batch is drawn, per-example gradients are clipped to a fixed bound to limit sensitivity, and Gaussian noise is added to the averaged clipped gradients. The following definition formalizes these mechanisms and provides the update rules for DP-SGD and DP-SignSGD.

\begin{definition}\label{dp:def:optimizers}
For $k\ge0$, let the learning rate be $\eta$, variance $\sigma_{\text{DP}}^2$, and let the batches be $\gamma_k$ of size $B$ modeled as i.i.d. uniform random variables taking values in $\{1,\dots,N\}$. Let $g_k$ be the private gradient, defined as
\begin{equation}\label{dp:eq:privategrad}
    g_k \coloneqq \frac{1}{B} \sum_{i \in \gamma_k} \mathcal{C}[\nabla f_i(x_k)] +\frac{1}{B} \mathcal{N}(0,C^2\sigma_{\text{DP}}^2 I_d)
\end{equation}
and $\mathcal{C}[\cdot]$ be the clipping function $ \mathcal{C}[x] = \min\left\{\frac{C}{\norm{x}_2},1\right\}x$.

The iterates of DP-SGD are defined as
\begin{equation}\label{dp:eq:dpsgd}\textstyle
    x_{k+1} = x_k - \eta g_k,
\end{equation}
while those of DP-SignSGD are defined as
\begin{equation}\label{dp:eq:dpSignSGD}\textstyle
    x_{k+1} = x_k - \eta \sign\left[ g_k\right],
\end{equation}  
where $\sign[\cdot]$ is applied component-wise. Finally, those of DP-Adam are defined in Eq.~\ref{dp:eq:dpadam} (Appendix~\ref{dp:sec:Aexperiments}).
\end{definition}

The following theorem from \citep{Abadi2016} gives the conditions under which DP-SGD, and thus also DP-SignSGD, is a differentially private algorithm.

\begin{theorem}\label{dp:thm:abadi}
For $q=\frac{B}{N}$ where $B$ is the batch size, $N$ is the number of training points, and $T$ is the number of iterations, $\exists c_1, c_2$ s.t. $\forall \varepsilon < c_1 q^2 T$, if the noise multiplier $\sigma_{\text{DP}}$ satisfies $ \sigma_{\text{DP}} \geq c_2 \frac{q \sqrt{T \log (1/\delta)}}{ \varepsilon}$, DP-SGD is  $(\varepsilon,\delta)$-differentially private for any $\delta > 0$.
\end{theorem}
In the following, we will often use $\sigma_{DP} = \frac{\sqrt{T} \Phi}{ \varepsilon}$, where $\Phi:= q \sqrt{ \log (1/\delta)}$ to indicate the DP noise multiplier.

\paragraph{SDE approximation.} The formal SDEs for DP-SGD and DP-SignSGD, together with the approximation statements and proofs, are given in Appendix~\ref{dp:sec:Asde}. Figure~\ref{dp:fig:sdevalid} shows that the continuous-time dynamics closely track the corresponding discrete algorithms in a quadratic setting.

\begin{figure}[t]
    \centering
    \includegraphics[width=0.99\linewidth]{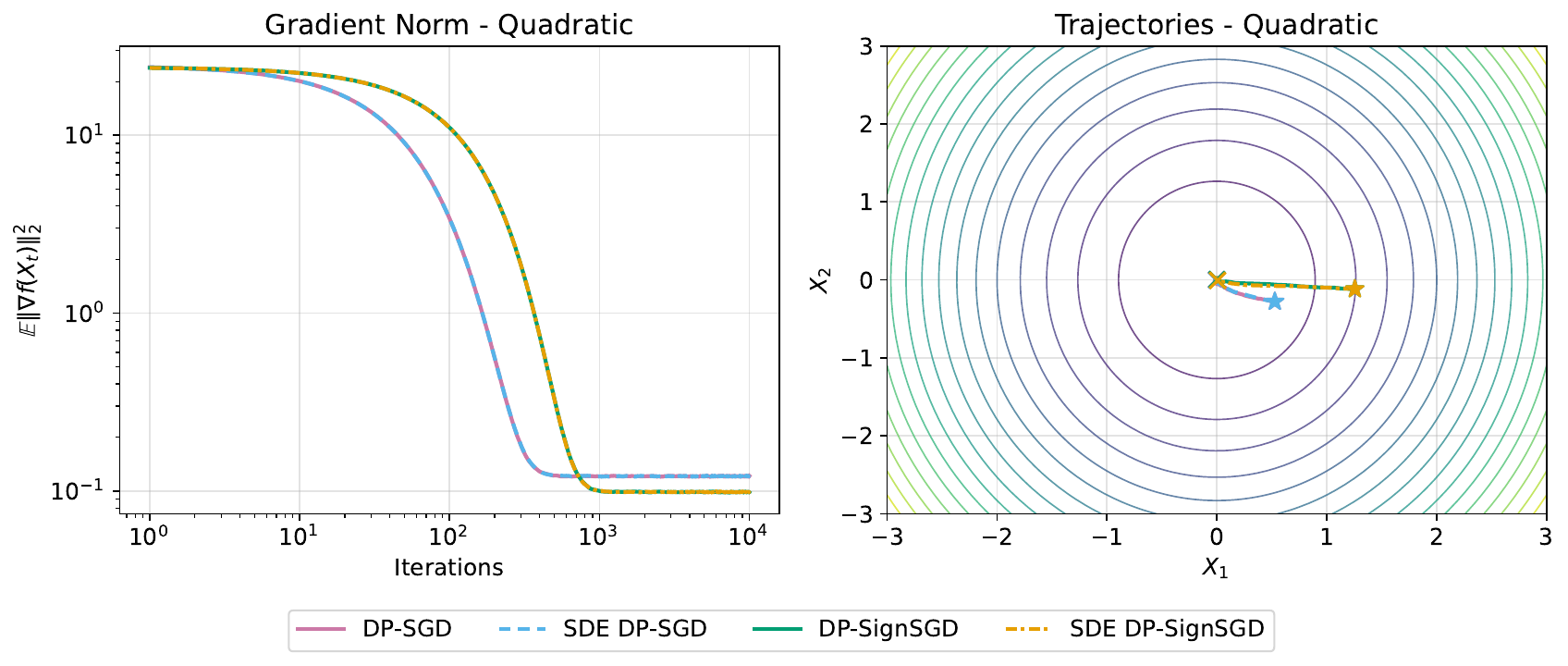}
    \caption{Validation of the SDE approximations for DP-SGD and DP-SignSGD on a quadratic objective. \textbf{Left:} Evolution of the expected squared gradient norm: the SDE predictions closely track the corresponding discrete algorithms for both DP-SGD and DP-SignSGD. \textbf{Right:} Average trajectories over the quadratic loss landscape: the continuous-time models reproduce the qualitative optimization paths of the discrete methods.}
    \label{dp:fig:sdevalid}
\end{figure}

\section{Formal Statements \& Insights: Privacy and Adaptivity}\label{dp:sec:theory}

\vspace{0.1cm}

In this section, we investigate how the privacy budget $\varepsilon$ influences convergence speed and shapes the \textit{privacy-utility trade-offs} in both the loss and the gradient norm. To do so, we leverage SDE models for DP-SGD and DP-SignSGD, which can be found in Theorem~\ref{dp:thm:sdesgd} and Theorem~\ref{dp:thm:sdesign}, respectively. In addition, Appendix~\ref{dp:sec:Asde} contains the first stationary distributions for these optimizers (Theorem~\ref{dp:thm:statdistr_sgd_formal} and Theorem~\ref{dp:thm:statdistr_sign_formal}). This section is organized as follows:

\begin{figure}
\centering
{\includegraphics[width=0.312\textwidth]{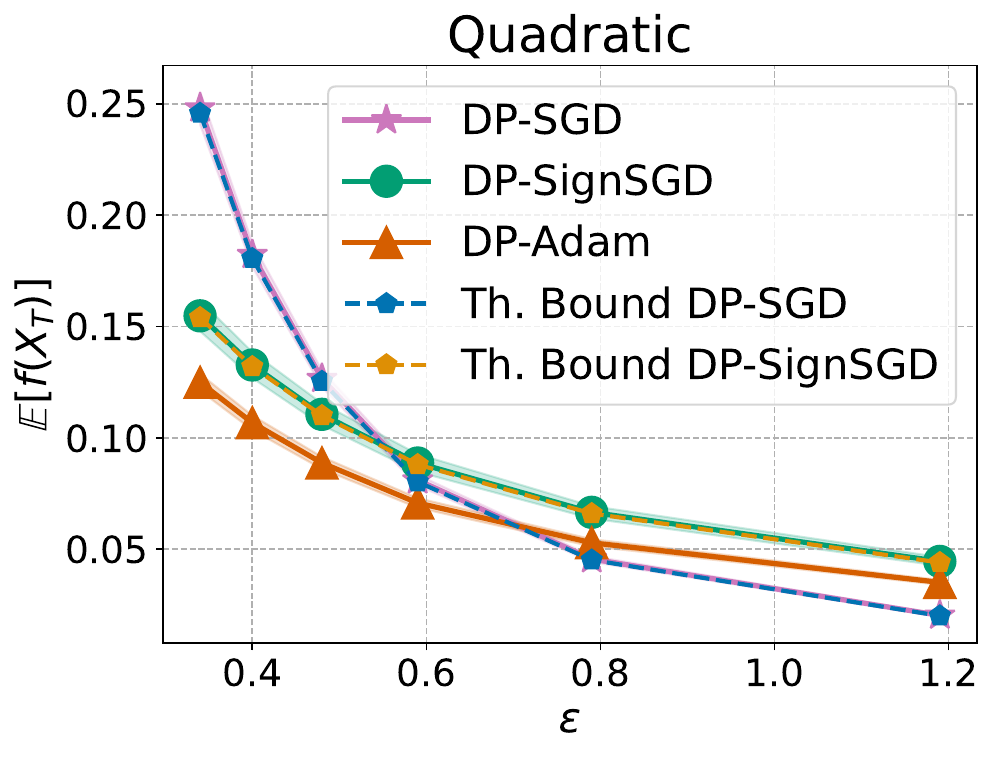} }%
{\includegraphics[width=0.305\textwidth]{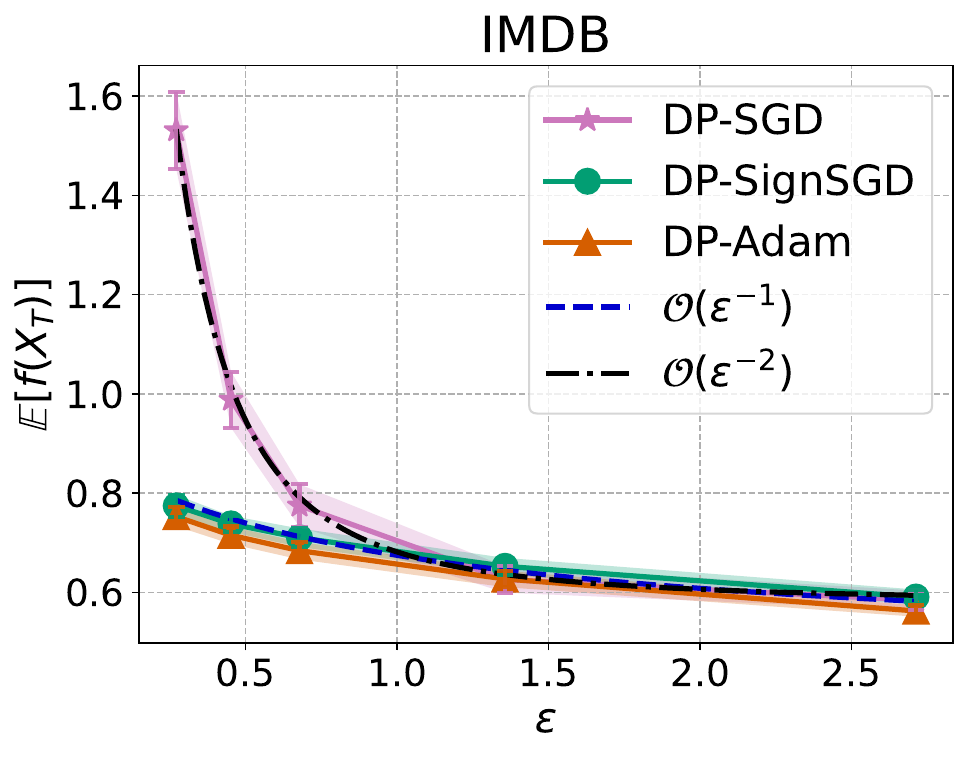} }%
{\includegraphics[width=0.301\textwidth]{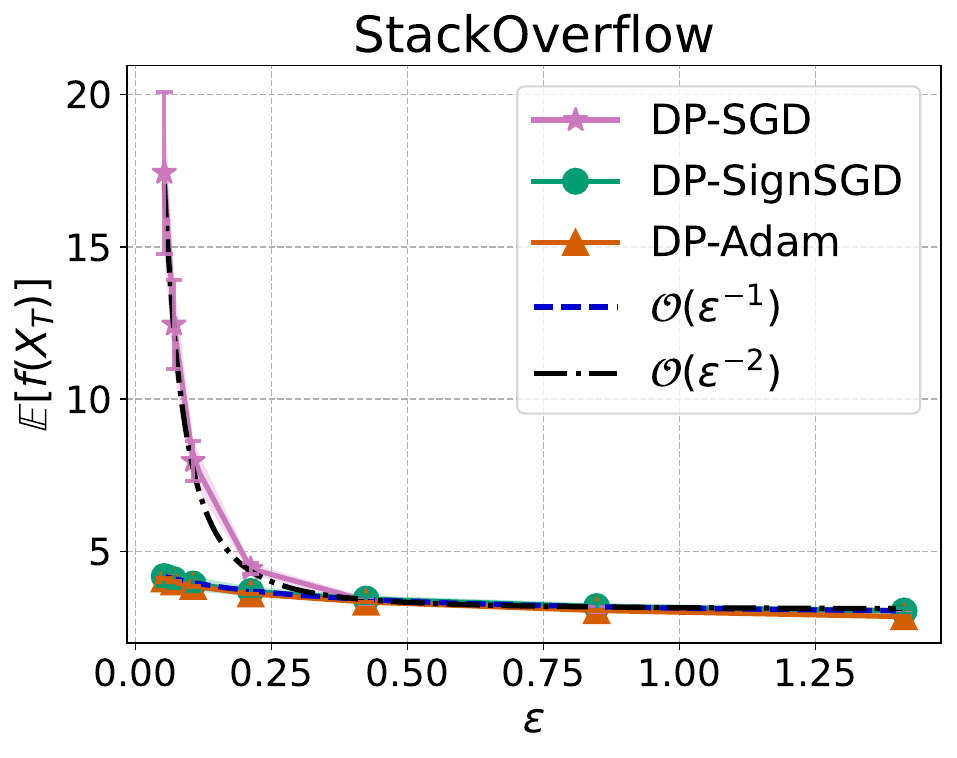}}

\caption{Empirical validation of the privacy-utility trade-off predicted by 
Theorem~\ref{dp:thm:lossbound_sgd} and Theorem~\ref{dp:thm:lossbound_sign}, 
comparing DP-SGD, DP-SignSGD, and DP-Adam: Our focus is on verifying the functional dependence of the asymptotic loss levels in terms of $\varepsilon$. \textbf{Left:} On a quadratic convex function $f(x)=\tfrac{1}{2}x^\top Hx$, the observed empirical loss values closely match the theoretical predictions (Eq.~\ref{dp:eq:ph2_dpsgd}, Eq.~\ref{dp:eq:ph2_dpsignsgd}). 
\textbf{Center and Right:} Logistic regressions on the IMDB dataset (center) and the StackOverflow dataset (right), confirm the same pattern: the utility of DP-SGD scales as $\tfrac{1}{\varepsilon^2}$, while the utility of DP-SignSGD scales linearly as $\tfrac{1}{\varepsilon}$. Across all settings, we observe that the insights obtained for DP-SignSGD extend to DP-Adam as well as to the test loss (see Figure~\ref{dp:fig:nm_scaling_test}). For experimental details see Appendix~\ref{dp:sec:fig1}.}
\label{dp:fig:nm_scaling}
\end{figure}

\vspace{0.1cm}

\begin{enumerate}[itemsep=0pt, leftmargin=*]
    \item \textbf{Protocol A (Section~\ref{dp:sec:ProtocolA}).} Section~\ref{dp:sec:dpsgd} analyzes DP-SGD, yielding bounds for the loss (Theorem~\ref{dp:thm:lossbound_sgd}) and the gradient norm (Theorem~\ref{dp:thm:gradbound_sgd}) in the $\mu$-PL and $L$-smooth cases, respectively: We observe that the convergence speed is \emph{independent} of $\varepsilon$, while the privacy-utility trade-off scales as $\bigo(\nicefrac{1}{\varepsilon^2})$. Section~\ref{dp:sec:dpsignsgd} analyzes DP-SignSGD, and Theorem~\ref{dp:thm:lossbound_sign} and Theorem~\ref{dp:thm:gradbound_sign} show a qualitatively different behavior: Convergence speed scales linearly with $\varepsilon$, while the privacy-utility terms scale as $\bigo(\nicefrac{1}{\varepsilon})$, making adaptivity advantageous if the privacy budget is small enough and the theorem assumptions describe the regime well. Finally, Theorem~\ref{dp:thm:eps_star} in Section~\ref{dp:sec:ada_matters} shows that when batch noise is large enough, the bound favors DP-SignSGD throughout the comparison. When batch noise is small, the outcome depends on the privacy budget: There exists $\varepsilon^\star$ such that for strict privacy ($\varepsilon < \varepsilon^\star$), DP-SignSGD is favored by the bound, while for looser privacy ($\varepsilon > \varepsilon^\star$), DP-SGD is favored.

\vspace{0.3cm}

    \item \textbf{Protocol B (Section~\ref{dp:sec:ProtocolB}).} In this section, we derive the optimal learning rates of DP-SGD and DP-SignSGD: The optimal rate for DP-SGD scales linearly in $\varepsilon$, while that of DP-SignSGD is independent of it. Under these parameter choices, they achieve the same asymptotic neighborhoods.
\end{enumerate}

The experiments validate these theoretical insights on real datasets\footnote{For all our experiments, we use the official GitHub repository \url{https://github.com/kenziyuliu/DP2} released with the Google paper \citep{li2023stp}.}. Crucially, the same insights derived from DP-SignSGD \textit{empirically} extend to DP-Adam as well as to test metrics: This suggests that the conclusions are not artifacts of the quadratic model, although the formal guarantees remain tied to the stated assumptions.

\vspace{0.3cm}

\paragraph{Notation.} In the following, we use the symbol $\lesssim$ to suppress absolute numerical constants (e.g., $2$, $\pi$, etc.), but not problem-dependent quantities such as $d$, $\mu$, $L$, or $\varepsilon$. This convention lightens the presentation.  We will often use $\textcolor{orange}{\boldsymbol{\varepsilon}}$ to highlight the privacy budget in relevant formulas. We use ``high-privacy'' to mean a small privacy budget, i.e., $\varepsilon \downarrow 0$. Whenever we state an $\varepsilon$-scaling such as $\mathcal{O}(1/\varepsilon)$, we refer to the leading $\varepsilon$-dependence as $\varepsilon \downarrow 0$ with all other quantities fixed under the protocol being discussed.

\subsection{Protocol A: Fixed Hyperparameters}\label{dp:sec:ProtocolA}

Following the tuning routine of \citep{li2023stp}, we conduct an extensive grid search to select optimal hyperparameters $(\eta,C,B,\ldots)$ for a chosen $\varepsilon$. To isolate the effect of $\varepsilon$, we then keep the optimal hyperparameters fixed as we vary $\varepsilon$. In particular, $\eta$ does \emph{not} depend on $\varepsilon$ or on other hyperparameters. This absolute comparison exposes structural differences in how DP noise interacts with adaptive vs non-adaptive updates.

\subsubsection{\texorpdfstring{DP-SGD: The \textit{Privacy-Utility Trade-Off} is $\bigo\left(\nicefrac{1}{\textcolor{orange}{\boldsymbol{\varepsilon^2}}}\right)$}{DP-SGD: The Privacy-Utility Trade-Off}}\label{dp:sec:dpsgd}

\vspace{-0.1cm}

By construction, a mini-batch can contain both \emph{clipped} and \emph{unclipped} per-example gradients. For exposition, we first study two idealized regimes: \textbf{Phase~1}, where all examples are clipped, and \textbf{Phase~2}, where none are clipped. This separation is purely pedagogical and allows us to isolate how the privacy budget $\textcolor{orange}{\boldsymbol{\varepsilon}}$ enters the dynamics. The fully realistic mixed setting, where clipped and unclipped examples coexist within the same batch, is handled by Theorem~\ref{dp:thm:mixed_phase_L_smooth}.

\newpage

\begin{theorem}\label{dp:thm:lossbound_sgd} Let $f$ be $\mu$-PL and $L$-smooth, then during

$\bullet$ Phase~1: when each gradient is clipped, the loss satisfies:
\begin{align}\label{dp:eq:ph1_dpsgd}\textstyle
    \E[f(X_t)] \lesssim 
    f(X_0) \underbrace{
    e^{-\frac{{\mu} C}{{\sigma_\gamma} \sqrt{d}} t}}_{\text{Decay}}
    + \left( 1 - e^{- \frac{{\mu} C}{{\sigma_\gamma} \sqrt{d}} t} \right) 
    \underbrace{\frac{T\eta  d^{\frac{3}{2}}  L C \sigma_\gamma }{\mu} 
    \left(\frac{\textcolor{orange}{\boldsymbol{\varepsilon^2}} }{B d T} +  \frac{\Phi^2}{B^2}\right) \frac{1}{\textcolor{orange}{\boldsymbol{\varepsilon^2}}}}_{\text{Privacy-Utility Trade-Off}};
\end{align}

\vspace{-0.1cm}

$\bullet$ Phase~2: when \textit{no} gradient is clipped, the loss satisfies:
\begin{align}\label{dp:eq:ph2_dpsgd}\textstyle
    \begin{split}
            \E[f(X_t)] \lesssim {f(X_0)} e^{-\mu  t} + \left( 1 -e^{-\mu  t}\right) \frac{T \eta d L}{\mu}\left(\frac{\textcolor{orange}{\boldsymbol{\varepsilon^2}}{\sigma_\gamma}^2}{BT} + C^2\frac{\Phi^2}{B^2}\right)\frac{1}{\textcolor{orange}{\boldsymbol{\varepsilon^2}}}.
    \end{split}
\end{align}
\end{theorem}

The decay rates are independent of $\textcolor{orange}{\boldsymbol{\varepsilon}}$: in Phase~2 they depend only on~$\mu$, while in Phase~1 normalization spreads the signal over the sphere of radius~$C$ \citep[Ch.~3]{Vershynin2018highdimensional}, giving a rate proportional to $C/(\sigma_\gamma \sqrt{d})$. In both phases, the \textit{privacy-utility trade-off} term scales as $\nicefrac{1}{\textcolor{orange}{\boldsymbol{\varepsilon^2}}}$ in the \textit{high-privacy} regime.

We now turn to analyzing SDE dynamics assuming only $L$-smoothness of $f$. The following theorem presents a bound on the expected gradient norm \textit{across} both phases \textbf{together}. We observe that the expected gradient norm admits the same $\bigo\left(\nicefrac{1}{\textcolor{orange}{\boldsymbol{\varepsilon^2}}}\right)$ scaling in the \textit{high-privacy} regime.

\vspace{0.1cm}

\begin{theorem}\label{dp:thm:gradbound_sgd}
Let $f$ be $L$-smooth, {\small $K_1 := \max\{1, \tfrac{\sigma_\gamma \sqrt{d}}{C}\}$}, and {\small $K_2 := \max\{\frac{\sigma_\gamma^2}{B}, \tfrac{C^2}{B d}\}$}. Then,

\vspace{-0.1cm}

\begin{align}\label{dp:eq:gradnormsgd_T}\textstyle
    \E \left[ \lVert \nabla f(X_{\Tilde{t}}) \rVert_2^2 \right] \lesssim K_1\left(\frac{f(X_0)}{\eta T}+ \eta d L \left(K_2+\frac{ \left(C\Phi\right)^2 T }{B^2\textcolor{orange}{\boldsymbol{\varepsilon^2}}}\right)\right),
\end{align}

\vspace{-0.1cm}

where $\Tilde{t}$ is a random time with uniform distribution on $[0,\tau]$.
\end{theorem}

\begin{figure}[H]
    \centering
    \includegraphics[width=0.99\linewidth]{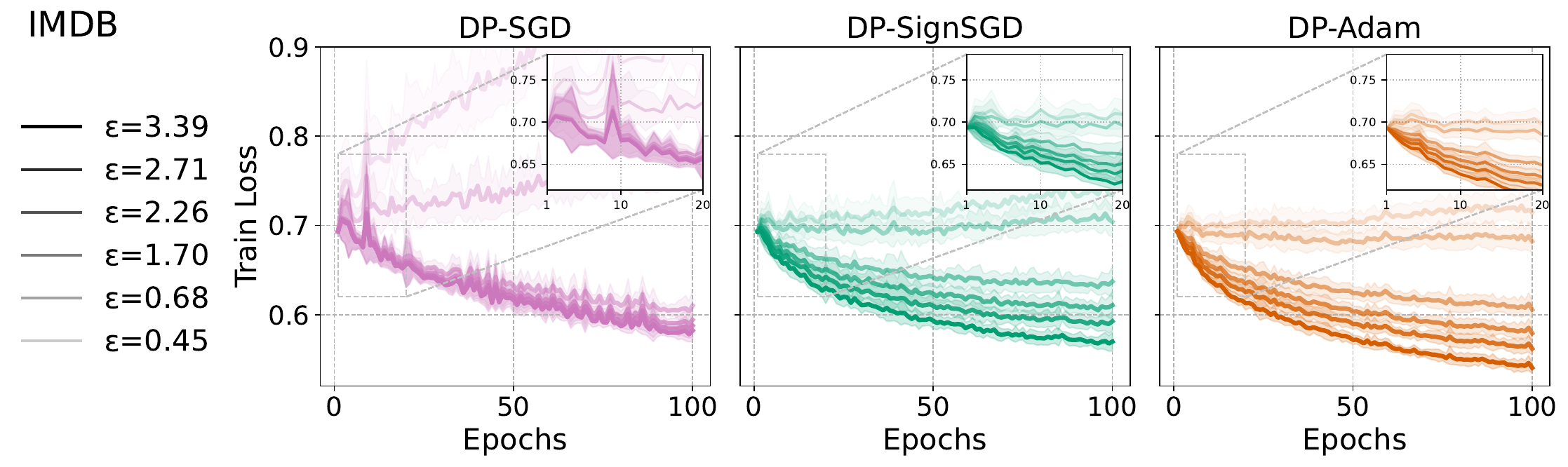}\\
    \includegraphics[width=0.99\linewidth]{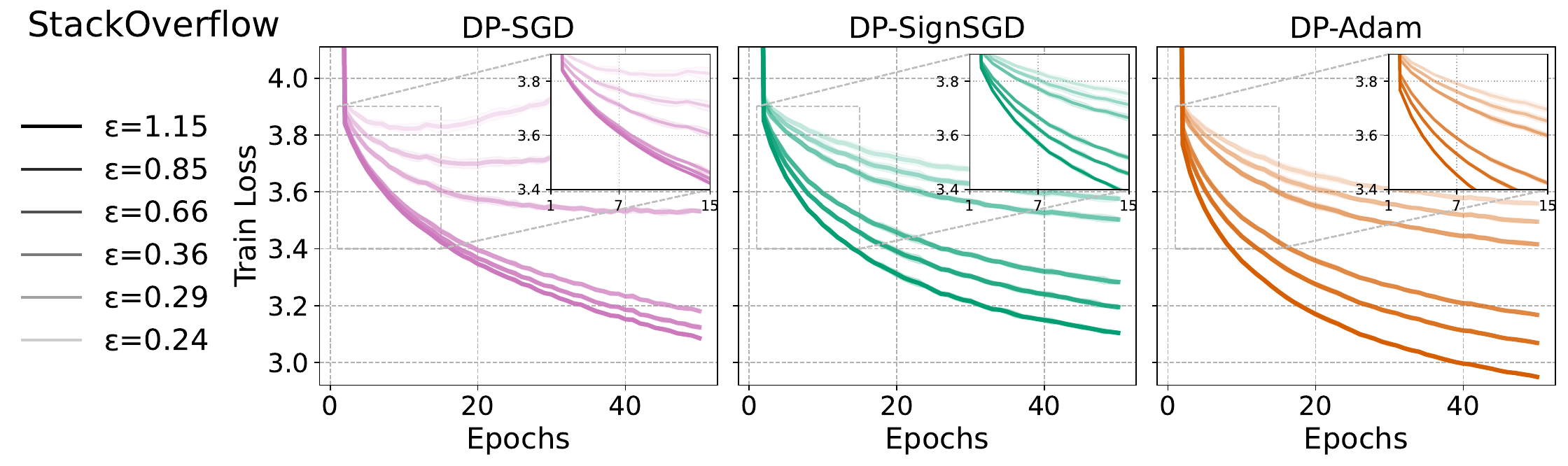}
    
    \vspace{-0.3cm}
    
    \caption{Empirical validation of the convergence speeds predicted by Theorem~\ref{dp:thm:lossbound_sgd} and Theorem~\ref{dp:thm:lossbound_sign}. We compare DP-SGD, DP-SignSGD, and DP-Adam as we train a logistic regression on the IMDB dataset (\textbf{Top Row}) and on the StackOverflow dataset (\textbf{Bottom Row}). In both tasks, we verify that when DP-SGD converges, its speed is unaffected by $\varepsilon$. As expected, it diverges when $\varepsilon$ is too small. Regarding DP-SignSGD and DP-Adam, they are faster when $\varepsilon$ is large and never diverge even when $\varepsilon$ is small. Crucially, Figure~\ref{dp:fig:speed_test_loss} shows that these insights are also verified on the test loss. For experimental details, see Appendix~\ref{dp:sec:fig2}.}
    \label{dp:fig:speed}
\end{figure}

\textbf{Takeaway.} Thm~\ref{dp:thm:lossbound_sgd} separates two effects: the \textit{decay} terms, which encode the convergence speed, and the \textit{privacy-utility} terms, which determine the asymptotic neighborhood under DP. It shows that the convergence speed of DP-SGD is unaffected by the privacy budget~$\textcolor{orange}{\boldsymbol{\varepsilon}}$: Figure~\ref{dp:fig:speed} empirically shows that, whenever DP-SGD does not diverge, its convergence speed is independent of~$\varepsilon$. Additionally, when $\varepsilon \rightarrow 0$, the  \textit{privacy-utility trade-off} scales as $\bigo\left(\nicefrac{1}{\textcolor{orange}{\boldsymbol{\varepsilon^2}}}\right)$, consistent with Thm~\ref{dp:thm:gradbound_sgd}. This insight is validated in Figure~\ref{dp:fig:nm_scaling}: on a quadratic function (left panel), the empirical loss matches the theoretical values from Thm~\ref{dp:thm:lossbound_sgd}, and the same scaling is reproduced when training classifiers on IMDB and StackOverflow (center and right panels). The behavior persists on the test loss (Figure~\ref{dp:fig:nm_scaling_test}).

\subsubsection{\texorpdfstring{DP-SignSGD: The \textit{Privacy-Utility Trade-Off} is $\bigo\left(\nicefrac{1}{\textcolor{orange}{\boldsymbol{\varepsilon}}}\right)$}{DP-SignSGD: The Privacy-Utility Trade-Off}}\label{dp:sec:dpsignsgd}

As for DP-SGD, we isolate the effect of $\textcolor{orange}{\boldsymbol{\varepsilon}}$ on the dynamics of DP-SignSGD and study the loss in each phase \textbf{separately}. Theorem~\ref{dp:thm:mixed_phase_L_smooth_sign} covers the general case.

\begin{theorem}\label{dp:thm:lossbound_sign} Let $f$ be $\mu$-PL and $L$-smooth. Then, during

$\bullet$ Phase~1: when the gradient is clipped, the loss satisfies:

\vspace{-0.1cm}

\begin{align} \label{dp:eq:ph1_dpsignsgd}
        \E[f(X_t)] \lesssim f(X_0) \underbrace{e^{\frac{-\mu B }{\sigma_\gamma  \sqrt{d T} } \frac{\textcolor{orange}{\boldsymbol{\varepsilon}}}{\Phi } t}}_{\text{Decay}} + \left( 1 - e^{\frac{-\mu B}{\sigma_\gamma  \sqrt{d T} } \frac{\textcolor{orange}{\boldsymbol{\varepsilon}}}{\Phi } t}\right) \underbrace{\frac{\sqrt{T}\eta L d^{\frac{3}{2}}\sigma_\gamma}{\mu B} \frac{\Phi}{ \textcolor{orange}{\boldsymbol{\varepsilon}}}}_{\text{Privacy-Utility Trade-Off}}; 
        \end{align}

\vspace{-0.1cm}
        
$\bullet$ Phase~2, i.e., when \textit{no} gradient is clipped, the loss satisfies:
        \begin{align} \label{dp:eq:ph2_dpsignsgd}
        \textstyle \E[f(X_t)] \lesssim f(X_0) \underbrace{e^{\frac{-\mu\textcolor{orange}{\boldsymbol{\varepsilon}} t}{\sqrt{\textcolor{orange}{\boldsymbol{\varepsilon^2}}\frac{\sigma_\gamma^2}{B} +  \frac{C^2\Phi^2}{B^2} T}} }}_{\text{Decay}} + \left( 1 - e^{ \frac{-\mu\textcolor{orange}{\boldsymbol{\varepsilon}} t}{\sqrt{\textcolor{orange}{\boldsymbol{\varepsilon^2}}\frac{\sigma_\gamma^2}{B} +  \tfrac{ C^2\Phi^2}{B^2} T}} }\right) \underbrace{\frac{\sqrt{T}\eta L d }{\mu}\sqrt{\tfrac{\textcolor{orange}{\boldsymbol{\varepsilon^2}}\sigma_\gamma^2}{BT} +  \tfrac{C^2\Phi^2}{B^2}} \frac{1}{\textcolor{orange}{\boldsymbol{\varepsilon}}}}_{\text{Privacy-Utility Trade-Off}}.
        \end{align}
\end{theorem}

In the \textit{high-privacy} regime, the decay rate is proportional to $\textcolor{orange}{\boldsymbol{\varepsilon}}$ in both phases (Eq.~\ref{dp:eq:ph1_dpsignsgd} and Eq.~\ref{dp:eq:ph2_dpsignsgd}), unlike DP-SGD, where it is independent of $\textcolor{orange}{\boldsymbol{\varepsilon}}$ (Eq.~\ref{dp:eq:ph1_dpsgd} and Eq.~\ref{dp:eq:ph2_dpsgd}). At the same time, the \textit{privacy-utility trade-off} term in both phases scales as $\bigo\left(\nicefrac{1}{\textcolor{orange}{\boldsymbol{\varepsilon}}}\right)$. This \textit{might} be more favorable than the $\bigo\left(\nicefrac{1}{\textcolor{orange}{\boldsymbol{\varepsilon^2}}}\right)$ scaling of DP-SGD in \textit{high-privacy} regimes.

\vspace{-0.1cm}

For $L$-smooth functions, the following result presents a bound on the expected gradient norm \textit{across} both phases \textbf{together}. As the bound scales as $\bigo\left(\nicefrac{1}{\textcolor{orange}{\boldsymbol{\varepsilon}}}\right)$, it suggests that adaptivity \textit{might} mitigate the effect of large privacy noise on performance. Intuitively, the $\sign[\cdot]$ effectively clips the privatized gradient signal, capping the update magnitude and reducing sensitivity to noise corruption.

\vspace{-0.1cm}

\begin{theorem}\label{dp:thm:gradbound_sign} Let $f$ be $L$-smooth and {\small $K_3:=\max \left\{\sqrt{\frac{\sigma_\gamma^2 \textcolor{orange}{\boldsymbol{\varepsilon^2}}}{BT}+ \frac{C^2\Phi^2}{B^2}},  \frac{\sigma_\gamma \Phi}{B} \sqrt{d} \right\}$}. Then,
    \begin{equation}\label{dp:eq:gradnormsign}\textstyle
        \E \left[ \lVert \nabla f(X_{\Tilde{t}}) \rVert_2^2 \right] \lesssim K_3\left(\frac{f(X_0)}{\eta\sqrt{T}} + \eta d L \sqrt{T} \right) \frac{1}{\textcolor{orange}{\boldsymbol{\varepsilon}}},
    \end{equation}
    where $\Tilde{t}$ is a random time with uniform distribution on $[0,\tau]$.
\end{theorem}

\vspace{-0.1cm}

\textbf{Takeaway.} Theorem~\ref{dp:thm:lossbound_sign} suggests that the privacy noise directly enters the convergence dynamics of DP-SignSGD, making its behavior qualitatively different from DP-SGD: The center column of Figure~\ref{dp:fig:speed} confirms that DP-SignSGD converges faster for larger $\textcolor{orange}{\boldsymbol{\varepsilon}}$. It also shows that, in these experiments, it does not diverge as drastically as DP-SGD for small $\textcolor{orange}{\boldsymbol{\varepsilon}}$. This is shown more clearly in Figure~\ref{dp:fig:nm_scaling}, where we validate that the asymptotic loss scales with $\frac{1}{\textcolor{orange}{\boldsymbol{\varepsilon}}}$, while that of DP-SGD scales with $\frac{1}{\textcolor{orange}{\boldsymbol{\varepsilon}}^2}$. Therefore, under Protocol~A and the regimes described by the bounds, adaptive methods are advantageous in high-privacy settings; the same qualitative behavior is observed empirically for DP-Adam and on the test loss (Figure~\ref{dp:fig:nm_scaling_test}).

\vspace{-0.2cm}

\subsubsection{When adaptivity really matters under fixed hyperparameters.}\label{dp:sec:ada_matters}

\vspace{-0.1cm}

In this subsection, we quantify when an adaptive method such as DP-SignSGD achieves better utility than DP-SGD. To this end, we compare \textit{Privacy-Utility} terms of Phase~2 for both methods and derive conditions on the two sources of noise that govern the dynamics: the batch noise size $\sigma_{\gamma}$ and the privacy budget $\varepsilon$.

\begin{theorem}\label{dp:thm:eps_star}
If $\sigma_\gamma^2\ge B$, then the privacy-utility bound for DP-SignSGD is smaller than the corresponding DP-SGD bound. 
If $\sigma_\gamma^2 < B$, there exists a critical privacy level $\varepsilon^\star = \sqrt{\frac{C^2 T B}{N^2\left(B-\sigma_\gamma^2\right)} \log\left(\tfrac{1}{\delta}\right)}$ such that the privacy-utility comparison favors DP-SignSGD whenever $\varepsilon < \varepsilon^\star$.
\end{theorem}

\begin{figure}
    \centering
    \includegraphics[width=0.99\linewidth]{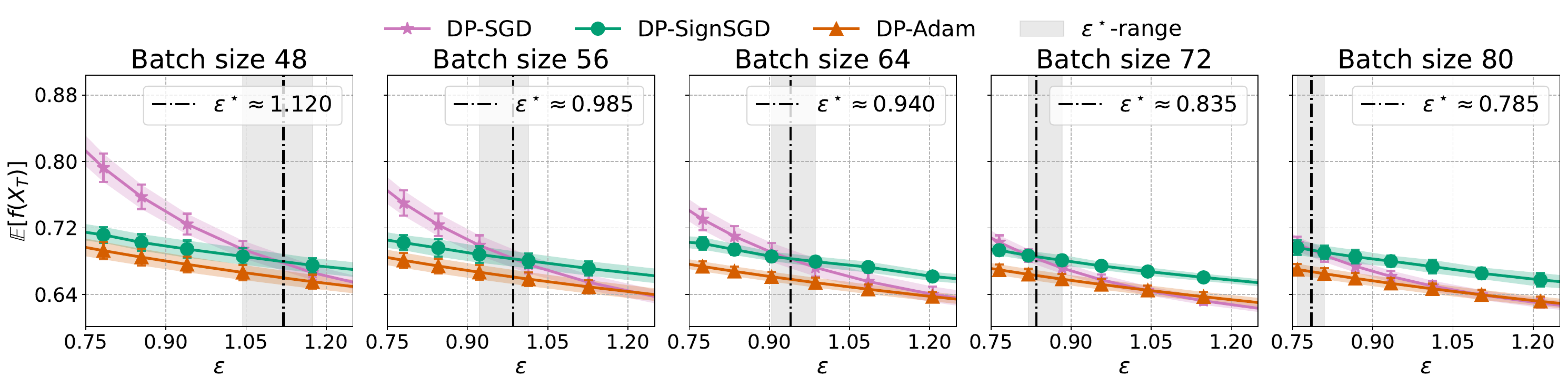}

    \caption{Logistic regression on IMDB dataset: From left to right, we decrease the batch noise, i.e., increase the batch size, taking values $B \in \{48,56,64,72,80\}$: As per Theorem~\ref{dp:thm:eps_star}, the privacy threshold $\varepsilon^\star$ that determines when DP-SignSGD is more advantageous than DP-SGD shifts to the left. This confirms that if there is more noise due to the batch size, less privacy noise is needed before the bound favors DP-SignSGD over DP-SGD. For experimental details, see Appendix~\ref{dp:sec:fig3}.}
\label{dp:fig:eps_star}
\end{figure}

\paragraph{Takeaway.} This result makes the comparison explicit: $i)$ Under \textbf{large batch noise ($\sigma_\gamma^2\ge B$)}, the DP-SignSGD bound gives better utility than the DP-SGD bound; $ii)$ Under \textbf{small batch noise ($\sigma_\gamma^2 < B$)}, the best optimizer depends on the privacy budget. For strict privacy ($\varepsilon < \varepsilon^\star$), the bound favors DP-SignSGD, while for looser privacy ($\varepsilon > \varepsilon^\star$), it favors DP-SGD. Thus, $\varepsilon^\star$ marks the threshold at which the advantage shifts from adaptive to non-adaptive methods when batch noise is small. By contrast, when batch noise is large, adaptive methods are already known to be more effective~\citep{compagnoni2025unbiased,compagnoni2025adaptive}, and the effect of DP noise is only marginal relative to the intrinsic stochasticity of the gradients. We verify this result empirically in Figure~\ref{dp:fig:eps_star}: As we increase the batch size $B$, $\varepsilon^\star$ decreases, in accordance with our theoretical prediction.

\newpage

\textbf{Practical Implication.} If hyperparameter re-tuning is infeasible and the target regime involves stronger privacy constraints, e.g., a lower privacy budget $\varepsilon$, or high stochasticity from small batches, adaptive methods are a natural choice. Otherwise, DP-SGD may be a better choice if it is tuned carefully.

\subsection{Protocol B: Best-tuned Hyperparameters}\label{dp:sec:ProtocolB}

We now mirror standard practice by allowing $(\eta, C)$ to be \emph{tuned} over an extensive grid search for each target privacy budget~$\varepsilon$. In contrast to Protocol~A, this leads us to derive the theoretical optimal learning rates, which, just as in empirical tuning, are allowed to depend on~$\varepsilon$ explicitly.

To select the optimal learning rate $\eta^\star$ for DP-SGD, we minimize the bound in Theorem~\ref{dp:thm:gradbound_sgd} and consequently derive the implied optimal privacy-utility trade-off for DP-SGD in the $L$-smooth case.

\begin{theorem}[DP-SGD]\label{dp:thm:sgd_opt}
    Let {\small$\eta^\star = \min\left\{\sqrt{\frac{f(X_0)}{dLT\sigma_{\gamma}^2}}, \sqrt{\frac{f(X_0)}{dL}}\frac{\textcolor{orange}{\boldsymbol{\varepsilon}} N}{C T}\right\}$}. Then the expected gradient norm bound of DP-SGD is $ \widetilde{\mathcal{O}}\left(\frac{C\sqrt{dLf(X_0)}}{\textcolor{orange}{\boldsymbol{\varepsilon}}N}\right)$, as we ignore logarithmic terms and those decaying in {\small$T$}.
\end{theorem}

This result aligns with the best-known privacy-utility trade-off obtained in prior works in these settings \citep{koloskova2023revisiting, bassily2014differentially}. Importantly, we notice that the optimal learning rate of DP-SGD scales linearly in $\varepsilon$ and the resulting asymptotic performance scales like $1/{\varepsilon}$.

To derive the optimal learning rate $\eta^\star$ of DP-SignSGD, we minimize the bound in Theorem~\ref{dp:thm:gradbound_sign}, and derive a privacy-utility trade-off in the $L$-smooth case.

\begin{theorem}[DP-SignSGD]\label{dp:thm:signsgd_opt}
    Let {\small$\eta^\star = \sqrt{\frac{f(X_0)}{dLT}}$}. The expected asymptotic gradient norm bound of DP-SignSGD  is {\small$\widetilde{\mathcal{O}}\left(\frac{C\sqrt{dLf(X_0)}}{\textcolor{orange}{\boldsymbol{\varepsilon}}N}\right)$}, as we ignore logarithmic terms and those decaying in $T$.
\end{theorem}

\begin{figure}[H]

    \includegraphics[width=0.99\linewidth]{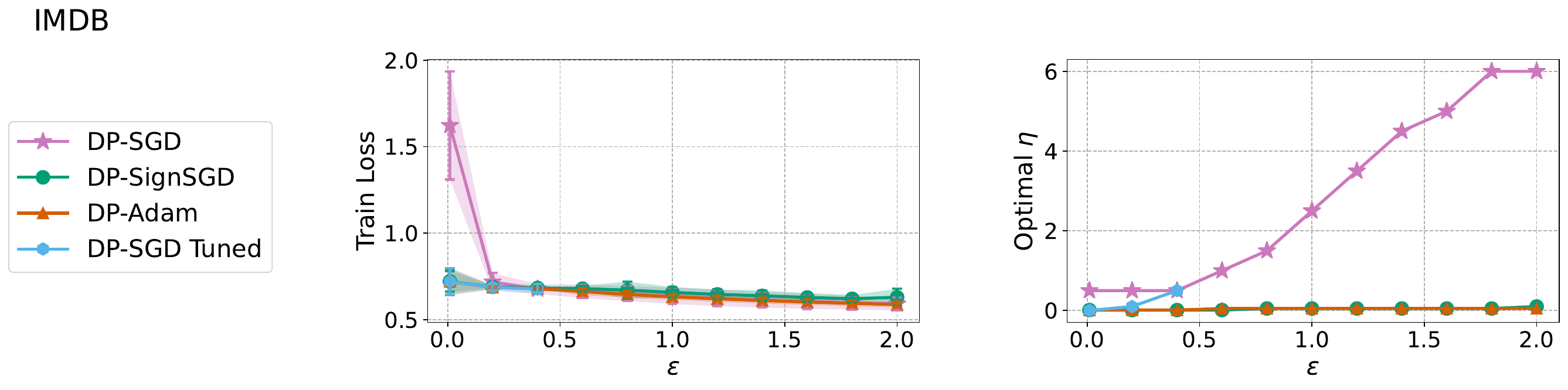}\\
    \includegraphics[width=0.99\linewidth]{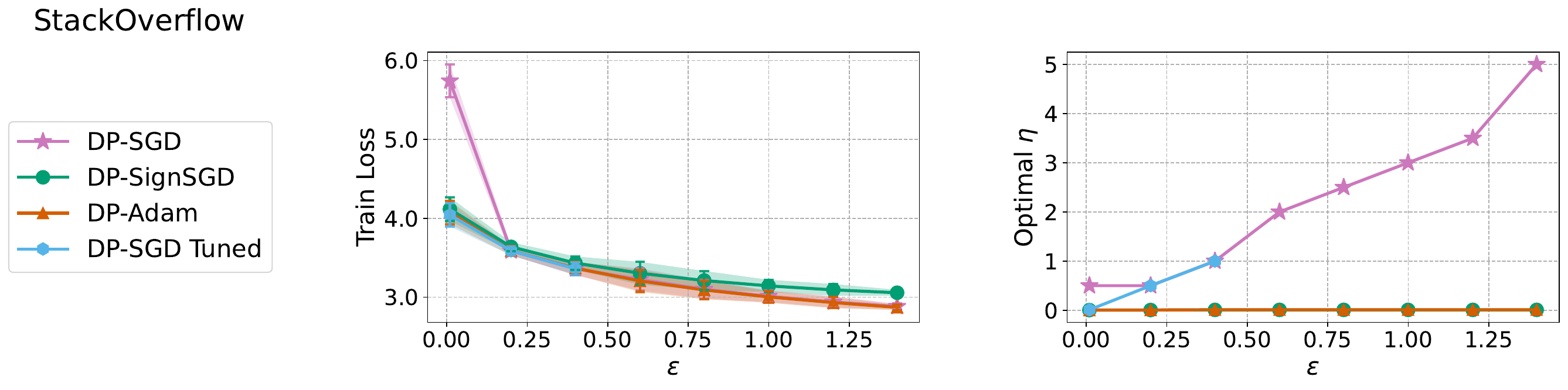}

    \caption{Empirical verification of Theorem~\ref{dp:thm:sgd_opt} and Theorem~\ref{dp:thm:signsgd_opt} under Protocol B on the IMDB dataset \textbf{(Top Row)} and on the StackOverflow dataset \textbf{(Bottom Row)}. We tune $(\eta, C)$ of each optimizer for each~$\varepsilon$ and confirm that: $i)$ all methods achieve comparable performance across privacy budgets; $ii)$ the optimal $\eta$ of DP-SGD scales linearly with~$\varepsilon$, while that of adaptive methods is essentially $\varepsilon$-independent; $iii)$ failing to sweep over the ``best'' range of learning rates causes DP-SGD to severely underperform, whereas adaptive methods are less sensitive in this experiment. On the \textbf{left}, DP-SGD degrades sharply for small $\varepsilon$. Indeed, the \textbf{right} panels show that the selected optimal $\eta$ flattens out, while the theoretical one would have decayed linearly further: The ``best'' $\eta$ was simply missing from the grid. \emph{A posteriori}, re-running the sweep with a larger grid (DP-SGD Tuned) recovers the scaling law and matches the performance of adaptive methods. For experimental details, see Appendix~\ref{dp:sec:fig4}.}
    \label{dp:fig:ProtocolB}
\end{figure}

Importantly, we observe that the asymptotic neighborhood of DP-SignSGD matches that of DP-SGD, while the optimal learning rate is independent of $\varepsilon$. This suggests that adaptivity automatically handles the privacy noise injection: This facilitates the transferability of optimal parameters to setups that require higher privacy. In contrast, DP-SGD needs retuning of the hyperparameters.

\textbf{Takeaway.} Our theory shows that while optimal learning rate scalings differ, the induced neighborhoods match. As shown in  Figure~\ref{dp:fig:ProtocolB}, our experiments verify that: $i)$ DP-SGD, DP-SignSGD, and DP-Adam exhibit similar asymptotic performance across a broad range of $\varepsilon$, even small values; $ii)$ the optimal learning rate of DP-SGD is linear in $\varepsilon$, while that of adaptive methods is almost independent of it.

\paragraph{Practical implication.} Hyperparameter searches are not free under DP: each evaluation consumes a portion of the privacy budget~\citep{papernot2021hyperparameter}, making fine learning-rate grids costly. This asymmetrically impacts the two optimizers. For DP-SGD, the optimal stepsize scales linearly with~$\varepsilon$ (Theorem~\ref{dp:thm:sgd_opt}), so the ``right'' $\eta^\star$ \emph{moves} as privacy tightens. If a fixed sweep grid misses a value close to  $\eta^\star$, the performance of DP-SGD can degrade sharply. This is illustrated in our experiments (Figure~\ref{dp:fig:ProtocolB}): in the left panel, the performance of DP-SGD drops because the selected ``optimal'' $\eta$ plateaus instead of decaying linearly as predicted (right panel) --- the true $\eta^\star$ was simply absent from the grid. By contrast, the optimal stepsize of DP-SignSGD (and empirically DP-Adam) is almost $\varepsilon$-invariant (Theorem~\ref{dp:thm:signsgd_opt}), so a single well-chosen $\eta$ transfers across privacy levels with little or no re-tuning. This helps explain prior empirical reports that non-adaptive methods deteriorate more severely under stricter privacy~\citep[Figure ~1]{zhou2020privateadaptive}, \citep[Figure ~5]{li2023stp}, \citep[Figure ~2]{asi2021privateadaptive}: a plausible cause is that their fixed grids did not track the $\varepsilon$-dependent $\eta^\star$ for DP-SGD. However, when both optimizers are carefully tuned, DP-SGD and DP-Adam match in performance in large-scale LLM fine-tuning~\citep[App.~S]{li2021large}.

\section{Conclusion}

This chapter closes Part~\ref{part:adaptivity} by applying the adaptive-noise viewpoint of Chapter~\ref{chap:adaptive} to a setting where the dominant stochasticity is imposed externally by a privacy budget. We studied how differential privacy noise interacts with adaptive compared to non-adaptive optimization through the lens of SDEs. Our results include explicit upper bounds on the expected loss and gradient norm, optimal learning rates, as well as the first characterization of stationary distributions for DP optimizers.

Under a \emph{fixed-hyperparameter} scenario (Protocol~A), the analysis reveals a sharp contrast: $i)$ DP-SGD converges at a speed independent of the privacy budget $\varepsilon$ while incurring a $\bigo\left(\nicefrac{1}{\varepsilon^2}\right)$ privacy-utility trade-off; $ii)$ DP-SignSGD converges at a speed proportional to $\varepsilon$ while exhibiting a $\bigo\left(\nicefrac{1}{\varepsilon}\right)$ privacy-utility trade-off. Additionally, when batch noise is large, the bounds favor adaptive methods in terms of utility, as the effect of DP noise is marginal compared to the intrinsic stochasticity of the gradients, confirming known insights from non-private optimization. When batch noise is small, the method favored by the analysis depends on the privacy budget: for strict privacy, the analysis favors DP-SignSGD, while for looser privacy, DP-SGD achieves better predicted overall performance.

Under a \emph{best-tuned} scenario (Protocol~B), the picture changes: theory and experiments agree that the optimal learning rate of DP-SGD scales linearly with $\varepsilon$, whereas the optimal learning rate of DP-SignSGD (and empirically DP-Adam) is approximately $\varepsilon$-independent. With this tuning, the induced privacy-utility trade-offs match in order and the methods achieve comparable asymptotic performance, including at very small $\varepsilon$. A practical implication is that adaptive methods require less re-tuning if regulations mandate tighter privacy budgets.

The theoretical insights are validated on both synthetic and real datasets. Importantly, the qualitative behavior observed for DP-SignSGD extends empirically to DP-Adam and to test metrics, underscoring the strength and generality of the framework.

The practical guidance depends on the tuning regime. If higher privacy requirements mandate a smaller~$\varepsilon$ and per-$\varepsilon$ re-tuning is impractical because retraining or tuning is costly (Protocol~A), adaptive private optimizers such as DP-SignSGD or DP-Adam are attractive choices: their performance scales more favorably as~$\varepsilon$ decreases compared to DP-SGD. When re-tuning is feasible (Protocol~B), DP-SGD and adaptive methods can reach comparable asymptotic performance. However, hyperparameter searches are not free under DP: each sweep consumes additional privacy budget~\citep{papernot2021hyperparameter}, making fine grids expensive. This creates an asymmetric risk: DP-SGD requires an $\varepsilon$-dependent learning rate ($\eta^\star \propto \varepsilon$), so if the sweep grid does not track this scaling, its performance can degrade sharply. In contrast, adaptive methods retain a portable, $\varepsilon$-independent learning rate, making them less sensitive to the privacy level and less costly to tune across the settings studied.

Together with Chapter~\ref{chap:adaptive}, the message of Part~\ref{part:adaptivity} is that adaptivity acts as a noise-shaping mechanism. It may slow the effective motion when noise is large, but it can also yield milder high-noise utility degradation and more transferable hyperparameters. The next part shifts from privacy noise to communication constraints, where stochasticity and normalization again interact with the structure of the algorithm.

\part{Compression, Distributed Noise, and Stability}
\label{part:compression}
\begin{partintro}{Part III at a glance}
Part~\ref{part:adaptivity} studied how optimizers reshape noise internally, through sign operations, adaptive preconditioners, and privacy-aware tuning.  Part~\ref{part:compression} moves this viewpoint to distributed training, where stochastic gradients are transformed before they reach the server, and where communication constraints become part of the optimization dynamics.

Chapter~\ref{chap:compression} studies compression not only as an engineering device for reducing communication, but as a stochastic transformation of the update.  In distributed learning, mini-batch noise, client averaging, and compression noise meet in the server-side dynamics, and the SDE separates their contributions.  This separation shows that unbiased and sign compression interact with noise in fundamentally different ways.  Unbiased compression preserves the expected update, but it can slow convergence, increase the asymptotic loss, and become fragile under large or heavy-tailed gradient noise.  Sign compression is biased, but it inherits a normalization effect that makes DSignSGD more resilient in precisely those regimes.

Chapter~\ref{chap:l0l1} then turns the same setting into a test of the SDE methodology itself.  Under $(L_0,L_1)$-smoothness, stability is not governed by a single global smoothness constant: it depends on local curvature, gradient size, batch-noise growth, compression, and normalization.  Standard SDEs can miss the resulting learning-rate restrictions, so the chapter introduces stability-corrected SDEs that recover the discrete stability thresholds in known cases and prescribe new ones in regimes where compression, affine-variance noise, and relaxed smoothness interact.

Together, these two chapters establish the compression-and-stability perspective of the thesis: the drift and diffusion describe how distributed communication reshapes stochastic dynamics, while stability-corrected SDEs show that the right continuous-time model must preserve the phenomenon of interest.
\end{partintro}


\chapter{Distributed Learning: Compression and Noise Resilience}
\label{chap:compression}

\noindent\hfill
\begin{minipage}{0.68\textwidth}
\small\itshape \setlength{\parskip}{0.45em}

\textnormal{\textbf{Rustem:}} ``I have been looking into distributed methods.''

\textnormal{\textbf{Me:}} ``Cool!''

\textnormal{\textbf{Rustem:}} ``Can you do it?''

\textnormal{\textbf{Me:}} ``Yep...''

\textnormal{\textbf{Rustem:}} ``With SDEs?''

\textnormal{\textbf{Me:}} \textnormal{(with unnecessary Snape-level gravity)} ``Always.''
\end{minipage}

\vspace{1.25em}


Part~\ref{part:adaptivity} studied how adaptive normalization and privacy constraints change the way noise impacts the dynamics. Part~\ref{part:compression} asks what happens when the noise is transformed by communication constraints. Distributed training makes large models and datasets manageable by splitting computation across several clients, but it also moves the bottleneck to the synchronization between clients and the server. Compression, local computation, and asynchronous communication are all designed to reduce this bottleneck; this chapter focuses on compression.

Gradient compression---through quantization, sparsification, or sign-based messages---reduces communication by changing what each client sends to the server. From the viewpoint of this thesis, this is not only an engineering modification. It changes the stochastic update itself. Mini-batch noise, client averaging, and compression noise are entangled in the discrete algorithm, and the role of the SDE is to separate them into drift and diffusion terms that can be compared. The sign operation also reappears, but with a different meaning from Part~\ref{part:adaptivity}: here it is first a communication primitive, while its normalization effect becomes a consequence of sending only signs.

This chapter derives SDEs for Distributed SGD (DSGD), Distributed Compressed SGD (DCSGD), and Distributed SignSGD (DSignSGD). The resulting models show that unbiased and sign compression behave differently. DCSGD preserves the mean update, but compression enlarges the diffusion, slows convergence, and makes the method fragile under large or heavy-tailed gradient noise. DSignSGD is biased, but the sign map normalizes the communicated update, making the resulting dynamics robust in regimes where unbiased methods break down.

The SDEs also yield scaling laws linking the learning rate, batch size, compression rate, and number of clients. These laws follow the observable-preserving principle of Chapter~\ref{chap:background}: they are not claims that the entire stochastic process is unchanged, but rules for preserving selected performance quantities. In this way, the chapter opens Part~\ref{part:compression}: it treats compression as a transformation of stochastic dynamics, and it prepares Chapter~\ref{chap:l0l1}, where the limits of the same SDE methodology are tested through stability under more realistic smoothness assumptions.

\begin{guidingbox}
\textbf{Question.} How does compression change the stochastic dynamics of distributed learning?

\textbf{Answer.} The SDEs separate mini-batch noise, client averaging, and compression noise. Unbiased compression preserves the mean update but increases the effective variance, whereas sign compression introduces bias and simultaneously normalizes the communicated update. This makes the two classes behave differently under large or heavy-tailed noise and leads to distinct scaling laws for learning rate, batch size, compression rate, and number of clients.

\textbf{Reader payoff.} The chapter reframes compression as a noise-shaping mechanism rather than only a communication-saving trick. The reader learns why unbiased and sign compression respond differently to the same stochastic gradients, and how SDE-derived scaling laws can guide compressed distributed training.
\end{guidingbox}

\paperbasedon{Monzio Compagnoni et al., \textit{Unbiased and Sign Compression in Distributed Learning: Comparing Noise Resilience via SDEs} (AISTATS 2025)}{Appendix~\ref{app:compression}}

\section{Introduction} \label{dcsgd:sec:intro}

This chapter applies the SDE toolkit of Chapter~\ref{chap:background} to distributed optimization with compressed communication. We consider the standard distributed empirical-risk objective
\begin{equation}
    \min_{x\in\R^d} \left[f(x) \eqdef \frac{1}{N}\sum_{i=1}^N f_i(x)\right],
\end{equation}
where $f_i$ represents the loss over the local data of the $i$-th client and $x$ denotes the vector of trainable parameters. At each iteration, several clients compute stochastic gradients locally and communicate updates to a central server. The communication step is the point at which this chapter departs from the single-machine setting studied in Part~\ref{part:adaptivity}.

We focus on algorithms that use lossy compression: they trade some precision in communication for lower bandwidth usage and faster distributed training. Compression operators are commonly divided into two classes. \textit{Unbiased} compressors, such as sparsification~\citep{khirirat2018distributed} and quantization~\citep{horvoth2022natural}, preserve the update in expectation and are theoretically well understood~\citep{khirirat2018distributed, horvath2023stochastic, mishchenko2024distributed, gorbunov2020unified, condat2024locodl}. \textit{Biased} compressors, such as sign~\citep{bernstein2018signsgd, safaryan2021signsgd, karimireddy2019errorfeedback}, Top-$k$ and sparsified updates with memory~\citep{alistarh2018convergence, stich2018sparsified, beznosikov2023biased}, and low-rank compression~\citep{vogels2019powersgd, safaryan2021fednl, islamov2023distributed, qian2021basis}, often perform well empirically~\citep{seide20141}. The central question of the chapter is how these two classes differ dynamically, especially in their interaction with hyperparameters and with large or heavy-tailed gradient noise.

We compare \textit{unbiased} Distributed Compressed SGD (DCSGD) with Distributed SignSGD (DSignSGD), a representative \textit{biased} compression method. The focus on sign compression is motivated by its communication efficiency~\citep{bernstein2018signsgd}, its empirical behavior in noisy regimes~\citep{chen2024symbolic, kunstner2024heavy}, and its connection to Adam~\citep{balles2018dissecting}. This connection also links the chapter to the sign-based normalization mechanism studied in Chapter~\ref{chap:adaptive}. Here, however, the sign operation is interpreted through distributed communication: it is not introduced as an adaptive optimizer, but as an extreme compressor whose normalization effect changes the resulting stochastic dynamics.

\begin{figure}[H]
   \centering

    \subfloat{{\includegraphics[width=0.49\linewidth]{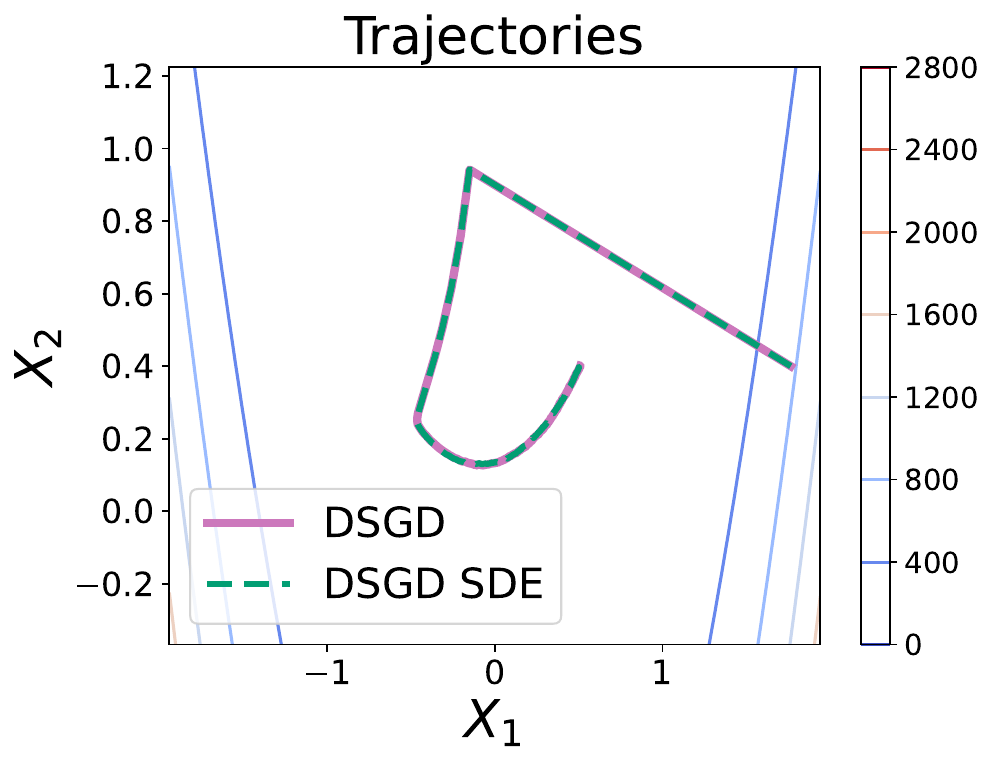} }}%
    \subfloat{{\includegraphics[width=0.49\linewidth]{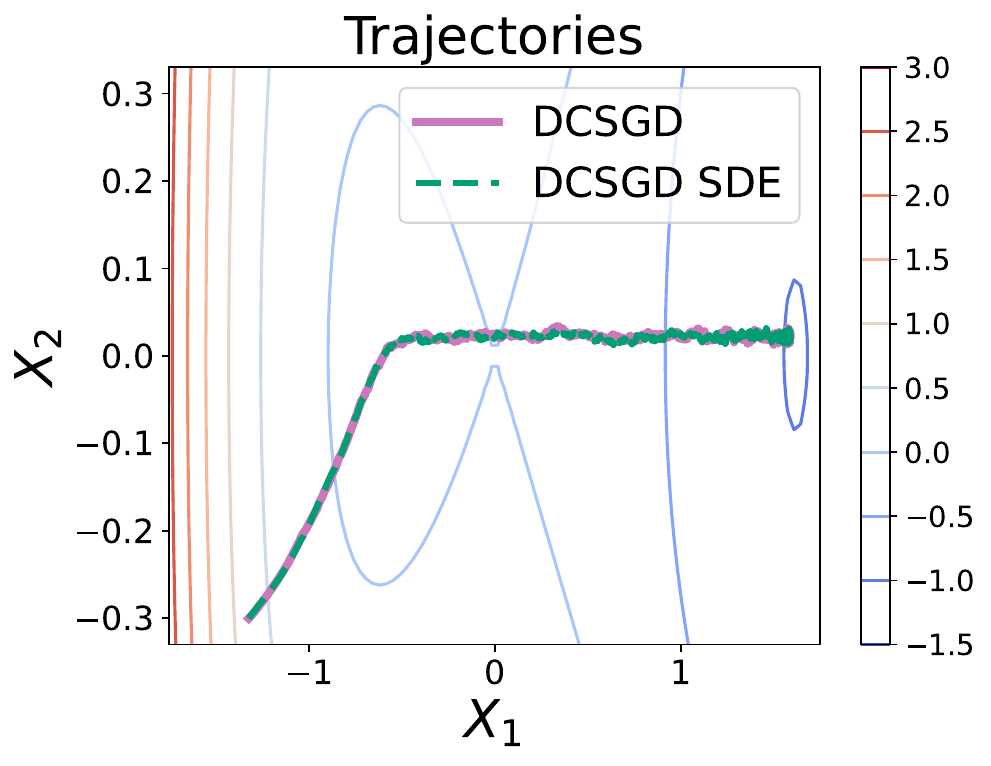} }} \\
    \subfloat{{\includegraphics[width=0.49\linewidth]{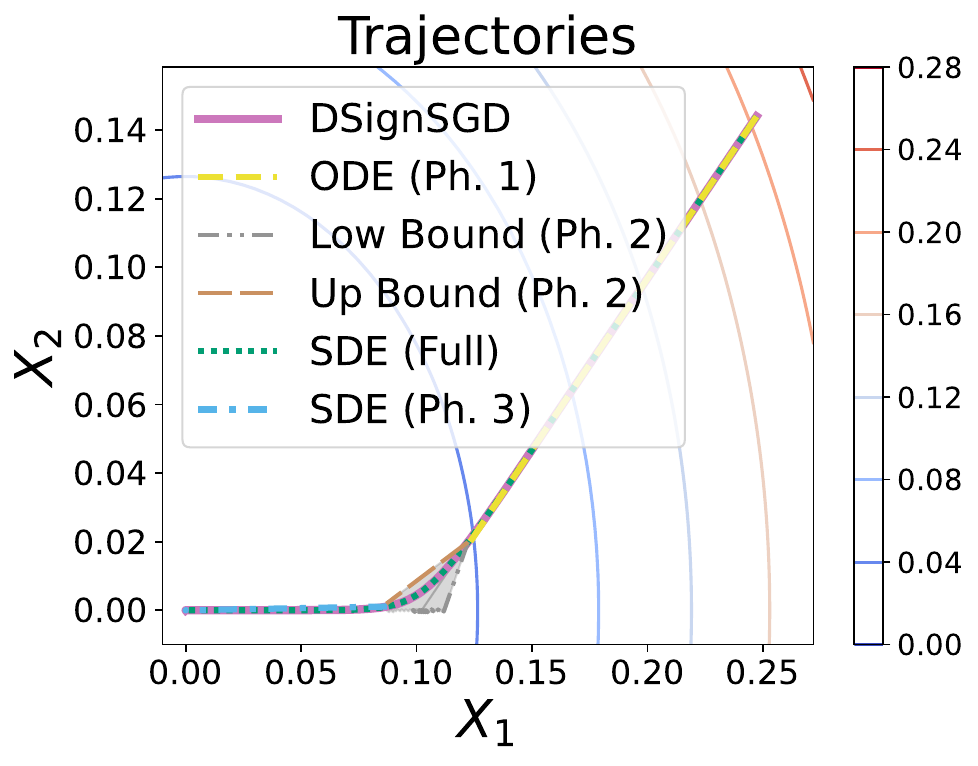} }}%
    \subfloat{{\includegraphics[width=0.49\linewidth]{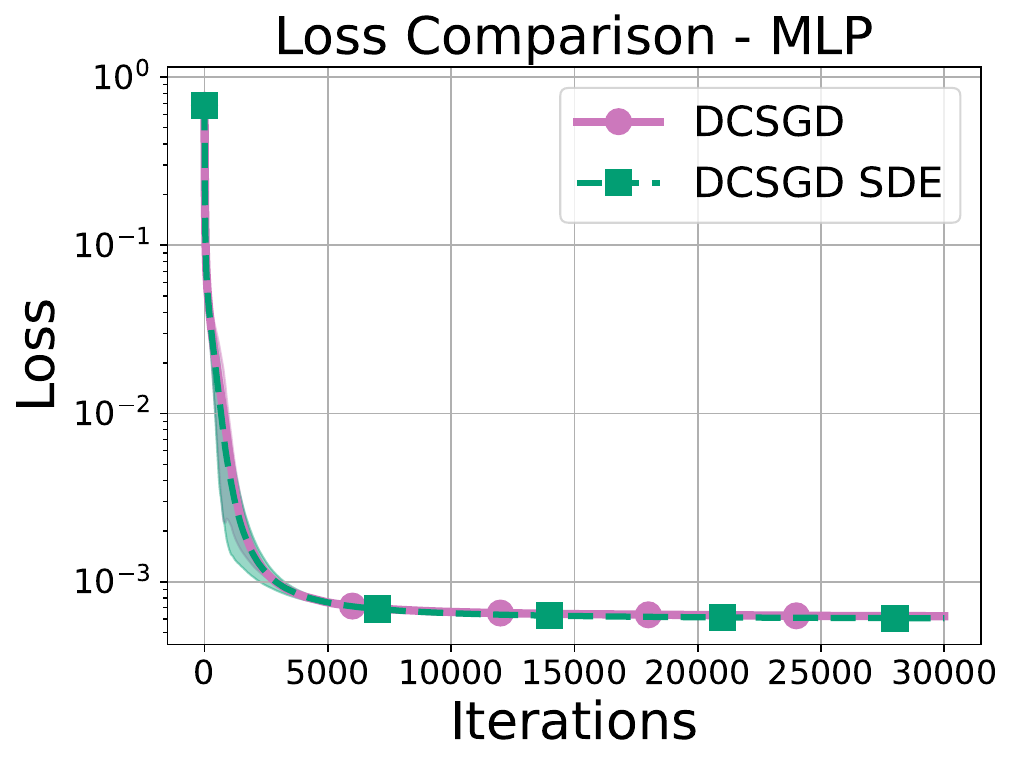} }}%
    \caption{Empirical validation that the trajectories of the SDEs match those of the respective algorithms, averaged over $500$ runs: DSGD - DSGD (Theorem~\ref{dcsgd:thm:DSGD_Theorem}) on a Rosenbrock function ({\bf Upper-Left}); DCSGD (Theorem~\ref{dcsgd:thm:DCSGD_Theorem}) with Rand-$k$ on an Embedded Saddle ({\bf Upper-Right}); DSignSGD on a Convex Quadratic: As per Theorem~\ref{dcsgd:thm:DSignSGD_Theorem}, the dynamics of DSignSGD can be partitioned into three phases --- Not only the ``Full'' SDE is a faithful model for DSignSGD through the whole dynamics, but so are the ODE of Phase~1 and the SDE of Phase~3 in their respective phases. Importantly, the bound that characterizes Phase~2 captures the dynamics as prescribed ({\bf Bottom-Left}); The SDEs and the optimizers move at the same speed — DCSGD on an MLP ({\bf Bottom-Right}). For details, see Appendix~\ref{dcsgd:app:Exper}.}
    \label{dcsgd:fig:SDEs}%
\end{figure}

\textbf{What this chapter does.} The chapter follows the same derive--read--test pattern as the previous chapters. First, DSGD provides the uncompressed distributed baseline. Its SDE shows how client averaging reduces the effective mini-batch noise and yields the reference scaling law involving learning rate, batch size, and number of clients. Second, we derive the SDE of DCSGD. Since unbiased compression preserves the drift but increases the diffusion, the SDE quantifies how compression slows convergence and worsens the asymptotic loss through an additional noise term. Third, we derive the SDE of DSignSGD. The sign map changes the drift itself: the noise level enters the effective descent speed, while the stationary loss and covariance scale more mildly with large or heavy-tailed noise. Finally, the chapter turns these SDE-level comparisons into scaling laws and validates the predictions on several architectures and datasets. Figure~\ref{dcsgd:fig:SDEs} illustrates the first step of this analysis by checking that the continuous-time models track the corresponding discrete algorithms.

\vspace{-0.2cm}

\section{Background on Distributed Learning}
\label{dcsgd:sec:RelatedWorks}

\vspace{-0.2cm}


\textbf{Communication-efficient distributed learning.} Distributed training reduces wall-clock time by splitting computation across clients, which makes communication with the server a major bottleneck~\citep{dean2012large, abadi2016tensorflow, sapio2021scaling}. Several families of methods address this bottleneck, including communication compression~\citep{seide20141, alistarh2018convergence, koloskova2019decentralized, koloskova2020decentralizeddeep, mishchenko2024distributed}, local computations and federated methods~\citep{stich2019local, gorbunov2021local, karimireddy2020scaffold, koloskova2020unified, mishchenko2022proxskip}, and asynchronous communication~\citep{islamov2024asgrad, mishchenko2022asynchronous}. This chapter focuses on lossy compression, where the update is communicated with reduced precision.

\textbf{Two classes of compression.} Existing theory often distinguishes \textit{unbiased} from \textit{biased} compression. Unbiased compressors are central in several convergence analyses~\citep{condat2022ef,PD2025, mishchenko2024distributed, islamov2021distributed}, whereas biased compressors are common in high-compression regimes and are often combined with memory, error-feedback, or error-control mechanisms~\citep{seide20141, karimireddy2019errorfeedback, stich2018sparsified, gao2023econtrol, fatkhullin2024momentum}. In federated settings, compression may also interact with data heterogeneity and client drift~\citep{stich2020communication, karimireddy2020scaffold}; here we keep clients homogeneous to isolate the drift--diffusion effect of compression itself. What remains less clear is how unbiased and biased schemes differ mechanistically. The comparison below isolates this difference: unbiased compression preserves the mean update but enlarges the stochastic fluctuations, whereas sign compression changes both the mean motion and the fluctuation structure.

\textbf{Heavy-tailed gradient noise.} Recent empirical evidence suggests that gradient noise in several deep-learning settings can be heavy-tailed~\citep{simsekli2019tailindex, zhang2020adaptive, gurbuzbalaban2021heavy, kunstner2024heavy}. Much of the classical compression literature assumes bounded variance, but this assumption may miss the regimes in which compression is most fragile. Recent work has therefore studied optimization under heavy-tailed noise~\citep{devlin2018bert, sun2023distributed, yang2022taming, gorbunov2023high}, sometimes combining compression with clipping to obtain robustness~\citep{khirirat2023clip21, li2023convergenceandprivacy, yu2023smoothed}. The analysis in this chapter shows that sign compression can provide robustness to heavy-tailed noise without adding an explicit clipping hyperparameter, whereas unbiased compression can fail when the noise lacks sufficient moments.

\section{Formal Statements \& Insights Through SDEs}\label{dcsgd:sec:Insights}

This section presents the SDE models of DSGD (Theorem~\ref{dcsgd:thm:DSGD_Theorem}), DCSGD (Theorem~\ref{dcsgd:thm:DCSGD_Theorem}), and DSignSGD (Theorem~\ref{dcsgd:thm:DSignSGD_Theorem}). As in the previous chapters, the purpose of these models is not only to approximate the discrete algorithms, but to read from the drift and diffusion how noise, compression, and client averaging affect convergence, stationary behavior, and scaling laws. Complete formal statements and proofs are deferred to Appendix~\ref{app:compression}.

\textbf{Assumptions and notation.} The stochastic gradient of the $i$-th client is written as
\begin{equation}
    \nabla f_{\gamma_i}(x) = \nabla f(x) + Z_i(x),
\end{equation}
where $Z_i(x)$ denotes the gradient noise and $Z_i(x)$ is independent of $Z_j(x)$ for $i\neq j$. If $Z_i(x)\in L^1(\R^d)$, we assume $\E[Z_i(x)]=0$. If $Z_i(x)\in L^2(\R^d)$, we assume $\mathrm{Cov}(Z_i(x))=\Sigma_i(x)$\footnote{We omit the size of the batch $\gamma$ unless relevant.} and require $\sqrt{\Sigma_i(x)}$ to be bounded and Lipschitz, to satisfy affine growth, and, together with its derivatives, to grow at most polynomially fast, as in \citet[Definition~2.5]{Malladi2022AdamSDE}. We also assume that each $Z_i(x)$ admits a smooth and bounded probability density function whose derivatives are integrable. This includes the Gaussian noise models often used in the SDE literature~\citep{ahn2012bayesian,chen2014stochastic,mandt2016variational,mandt2017stochastic,zhu2019anisotropic,wu2020noisy,Xie2021}, while also allowing heavy-tailed distributions such as Student's $t$. When deriving stationary distributions near an optimum, we use the standard local quadratic approximation $f(x)=\frac{1}{2}x^\top Hx$~\citep{ge2015escaping,levy2016power,jin2017escape,poggio2017theory,mandt2017stochastic,compagnoni2023sde}.

The notation is as follows. The local dataset of the $i$-th client has size $n_i$, the learning rate is $\eta>0$, and the batches $\{\gamma_k\}$ have size $B\geq 1$ and are modeled as i.i.d.~random variables uniformly distributed over $\{1,\dots,n_i\}$. Finally, $W_t$ denotes Brownian motion. All SDEs are understood in the weak-approximation sense introduced in Chapter~\ref{chap:background}.

\subsection{Distributed SGD}\label{dcsgd:sec:DSGD}

In this section, we derive an SDE model for Distributed SGD whose update rule is

\begin{equation} \label{dcsgd:eq:DUSGD_Discr_Update}
    x_{k+1} = x_{k} - \frac{\eta}{N}  \sum_{i=1}^{ N} \nabla f_{\gamma_i} (x_k).
\end{equation}

The DSGD model is the reference point for the compressed methods studied below. The following theorem gives its SDE, which we validate in Figure~\ref{dcsgd:fig:SDEs} on a simple landscape.
\begin{theorem}[Informal Statement of Theorem~\ref{dcsgd:thm:DSGD_SDE}] 
\label{dcsgd:thm:DSGD_Theorem}
The SDE of DSGD is
    \begin{equation}
    d X_t = - \nabla f(X_t) dt + \sqrt{\frac{\eta}{N B}} \sqrt{\hat{\Sigma}(X_t)} dW_t,
\end{equation}
where $\hat{\Sigma}(x)\eqdef  \frac{1}{N} \sum_{i=1}^{N} \Sigma_i(x)$ is the average of the covariance matrices of the $N$ clients.
\end{theorem}

Effectively, the SDE above is the distributed analogue of the single-node SGD model: client averaging replaces the batch size $B$ by the effective batch size $BN$. Using the SDE established in Theorem~\ref{dcsgd:thm:DSGD_Theorem}, we derive the convergence rate of DSGD for smooth functions that satisfy the PL condition \citep{karimi2016linear}.

\begin{theorem}\label{dcsgd:thm:DSGD_Convergence}
    If $f$ is $\mu$-PL, $L$-smooth, $ \tr(\Sigma_i(x)) < \mathcal{L}_{\sigma_i}$, $\overline{\mathcal{L}}_{\sigma} \eqdef \frac{1}{N} \sum_{i=1}^{N} \mathcal{L}_{\sigma_i}$, and let $S_t:=f(X_t) - f(X_*)$, then,
    \begin{equation}
        \E \left[ S_t \right] \leq  S_0 e^{- 2\mu t}  + (1 - e^{- 2\mu t}) \frac{\eta L \overline{\mathcal{L}}_{\sigma}} {4 \mu B N} .
    \end{equation}
\end{theorem}
For the general smooth non-convex functions the convergence guarantees are given in the next theorem.
\begin{theorem}\label{dcsgd:thm:DSGD_Convergence_Smooth}
    If $f$ is $L$-smooth, we use a learning rate scheduler $\eta_t$ such that $\phi^i_t = \int_0^t (\eta_s)^i ds$, $\phi^1_t \overset{t \rightarrow \infty}{\rightarrow} \infty$, $\frac{\phi^2_t}{\phi^1_t} \overset{t \rightarrow \infty}{\rightarrow} 0$, $\overline{\mathcal{L}}_{\sigma}\eqdef \frac{1}{N} \sum_{i=1}^{N} \mathcal{L}_{\sigma_i}$, and $\tilde{t}$ distributed as $\frac{\eta_{\tilde{t}}}{\phi^1_t}$,
    {\small 
    \begin{equation}
        \E \left[ \lVert \nabla f(X_{\tilde{t}}) \rVert_2^2\right] \leq \frac{f(X_0) - f(X_*)}{\phi^1_t}  + \frac{\eta L \overline{\mathcal{L}}_{\sigma} }{2 B  N} \frac{\phi^2_t}{\phi^1_t} \overset{t \rightarrow \infty}{\rightarrow} 0.
    \end{equation}}
\end{theorem}

\vspace{-0.1cm}

\paragraph{Observations on convergence guarantees:}
\begin{enumerate}
    \item In Theorem~\ref{dcsgd:thm:DSGD_Convergence}, the decay is $e^{-2 \mu t}$, as in SGD;
    \item In Theorem~\ref{dcsgd:thm:DSGD_Convergence}, the asymptotic expected loss scales inversely to $N$, i.e., DSGD attains a linear speedup with the number of clients $N$. Moreover, the stochastic term is proportional to the condition number $\frac{L}{\mu}$ of the Hessian of the loss, and scales with the average variance $\overline{\mathcal{L}}_{\sigma}$ of the gradient noise which is also observed in earlier works \citep{garrigos2023handbook};
    \item Analogous conclusions hold in Theorem~\ref{dcsgd:thm:DSGD_Convergence_Smooth}.
\end{enumerate}

\vspace{-0.1cm}

\subsection*{Scaling Laws: Preserving DSGD Performance}

As discussed in Chapter~\ref{chap:background}, the scaling laws in this thesis preserve selected observables rather than the full stochastic trajectory. Here the observable is the asymptotic performance predicted by the DSGD SDE. We ask how to change the learning rate, batch size, and number of clients while preserving this performance: DSGD with learning rate $\eta$, batch size $B$, and $N$ clients is compared with DSGD using learning rate $\kappa \eta$, batch size $\delta B$, and $\alpha N$ clients. The next result gives the resulting distributed linear scaling law.

\begin{proposition}\label{dcsgd:prop:DSGD_ScalingLaws}
   The scaling law to preserve the performance independently of $\delta$, $\kappa$, and $\alpha$ is $\frac{\kappa}{\alpha \delta} = 1$.
\end{proposition}

\vspace{-0.1cm}

\subsection{Distributed Compressed SGD}\label{dcsgd:sec:DCSGD}

Next, we study Distributed Compressed SGD whose update rule has the form
\begin{equation} \label{dcsgd:eq:DCSGD_Discr_Update}
    x_{k+1} = x_{k} - \frac{\eta}{N}  \sum_{i=1}^{ N} \mathcal{C}_{\xi_i} \left( \nabla f_{\gamma_i} (x_k) \right),
\end{equation}
where the stochastic compressors $\mathcal{C}_{\xi_i}$ are independent for different $i$ and satisfy $(i)$ $\E_{\xi_i} \left[ \mathcal{C}_{\xi_i} (x) \right] = x$ and $(ii)$ $\E_{\xi_i} \left[ \lVert \mathcal{C}_{\xi_i} (x) - x \rVert_2^2 \right] \leq \omega_i  \lVert x \rVert_2^2$ for some compression rates $\omega_i\ge 0$. The following theorem gives the SDE of DCSGD and reveals how gradient noise and \textit{unbiased} compression jointly determine the dynamics of DCSGD. Figure~\ref{dcsgd:fig:SDEs} validates the model on a simple landscape and on MLP training with \textit{Rand-$k$}.

\begin{theorem}[Informal Statement of Theorem~\ref{dcsgd:thm:DCSGD_SDE}] 
\label{dcsgd:thm:DCSGD_Theorem}
The SDE of DCSGD is
\begin{equation}
    d X_t = - \nabla f(X_t) dt + \sqrt{\frac{\eta}{N}} \sqrt{\Tilde{\Sigma}(X_t)} dW_t,
\end{equation}
where for $\Phi_{\xi_i,\gamma_i}(x) := \mathcal{C}_{\xi_i} \left( \nabla f_{\gamma_i} (x) \right) - \nabla f_{\gamma_i}(x)$ \small
\begin{equation}
    \Tilde{\Sigma}(x) = \frac{1}{ N} \sum_{i=1}^{ N} \left( \E_{\xi_i \gamma_i} \left[ \Phi_{\xi_i,\gamma_i}(x)\Phi_{\xi_i,\gamma_i}(x)^{\top} \right] + \Sigma_i(x) \right).
\end{equation}
\end{theorem}

The covariance matrix for DCSGD consists of the covariance matrix of DSGD plus an additional component due to the compression, e.g., for $k$-Sparsification, { \small $\Tilde{\Sigma}(x) = \left( \frac{d}{k} - 1  \right)\left(\nabla f(x)\nabla f(x)^{\top} +  \hat{\Sigma}(x)\right) + \hat{\Sigma}(x)$}.

We derive convergence rates for the loss value and gradient norm by leveraging the SDE derived in Theorem~\ref{dcsgd:thm:DCSGD_Theorem}. These recover the best-known results in the literature~\citep{khirirat2018distributed, li2020unified, PD2025}, while making the drift--diffusion mechanism underlying them explicit. We start with the convergence guarantees for PL functions.

\begin{theorem}\label{dcsgd:thm:DCSGD_Convergence}
    If $f$ is $\mu$-PL, $L$-smooth, $\overline{\omega} = \frac{\sum_{i=1}^{N} \omega_i}{N} $,  $ \tr(\Sigma_i(x)) < \mathcal{L}_{\sigma_i}$, $\overline{\mathcal{L}}_{\sigma} := \frac{ \sum_{i=1}^{N} \mathcal{L}_{\sigma_i}}{N}$, $\overline{\omega \mathcal{L}_\sigma}:=\frac{\sum_{i=1}^{N} \omega_i \mathcal{L}_{\sigma_i}}{N} $, $S_t:=f(X_t) - f(X_*)$, and $\Delta:= 1 -  \frac{\eta L^2 \overline{\omega}}{2 \mu N}$, then \small
\begin{equation}
     \E \left[ S_t\right] \leq S_0 \textcolor{PineGreen}{e^{- 2 \mu \Delta t}} + \left(1 -  \textcolor{PineGreen}{e^{- 2 \mu \Delta t}}\right) \frac{\eta L \left( \overline{\mathcal{L}}_{\sigma} + \textcolor{purple}{\overline{\omega \mathcal{L}_\sigma}} \right)}{4 \mu B N \Delta}.
\end{equation}
\end{theorem}

The next theorem gives a \textit{new} and \textit{general} condition on the learning rate scheduler to ensure the convergence of DCSGD for the general non-convex case.
\begin{theorem}
    If $f$ is $L$-smooth and the learning rate scheduler $\eta_t$ is such that $\phi^i_t = \int_0^t (\eta_s)^i ds$, $\phi^1_t \overset{t \rightarrow \infty}{\rightarrow} \infty$, $\frac{\phi^2_t}{\phi^1_t} \overset{t \rightarrow \infty}{\rightarrow} 0$, $\eta_t < \frac{2 N}{\eta L \overline{\omega}}$, and $S_0:=f(X_0) - f(X_*)$, then, $\E \left[\lVert \nabla f(X_{\Tilde{t}}) \rVert_2^2 \right]$ is smaller than
\begin{equation}
    \frac{1}{ 1  - \frac{ \eta L \overline{\omega}}{2 N} \frac{\phi^2_t}{\phi^1_t} } \left( \frac{S_0}{\phi^1_t}  + \frac{\phi^2_t}{\phi^1_t} \frac{\eta L \left( \overline{\mathcal{L}}_{\sigma} +  \textcolor{purple}{\overline{\omega \mathcal{L}_\sigma}} \right)}{2 B N}  \right) \overset{t \rightarrow \infty}{\rightarrow} 0,
\end{equation}
where $\Tilde{t}$ is a random time with distribution $\frac{\eta_{\Tilde{t}} - \frac{\eta L \overline{\omega}}{2 N} (\eta_{\Tilde{t}})^2}{\phi^1_t - \frac{\eta L \overline{\omega}}{2 N} \phi^2_t}$.
\end{theorem}

\begin{figure*}%

    \begin{tabular}{@{}cc@{}}
 
    \includegraphics[width=0.55\linewidth]{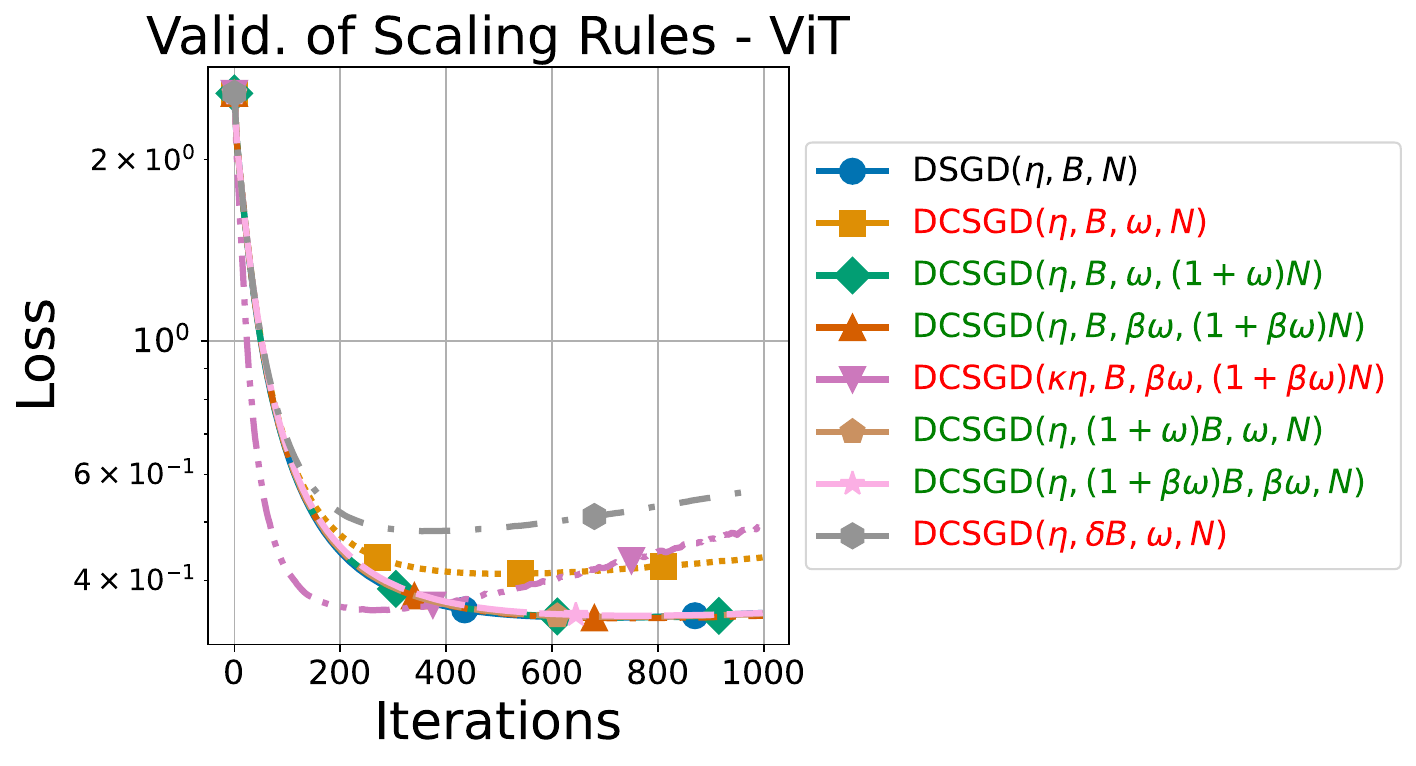}  & 
       \includegraphics[width=0.55\linewidth]{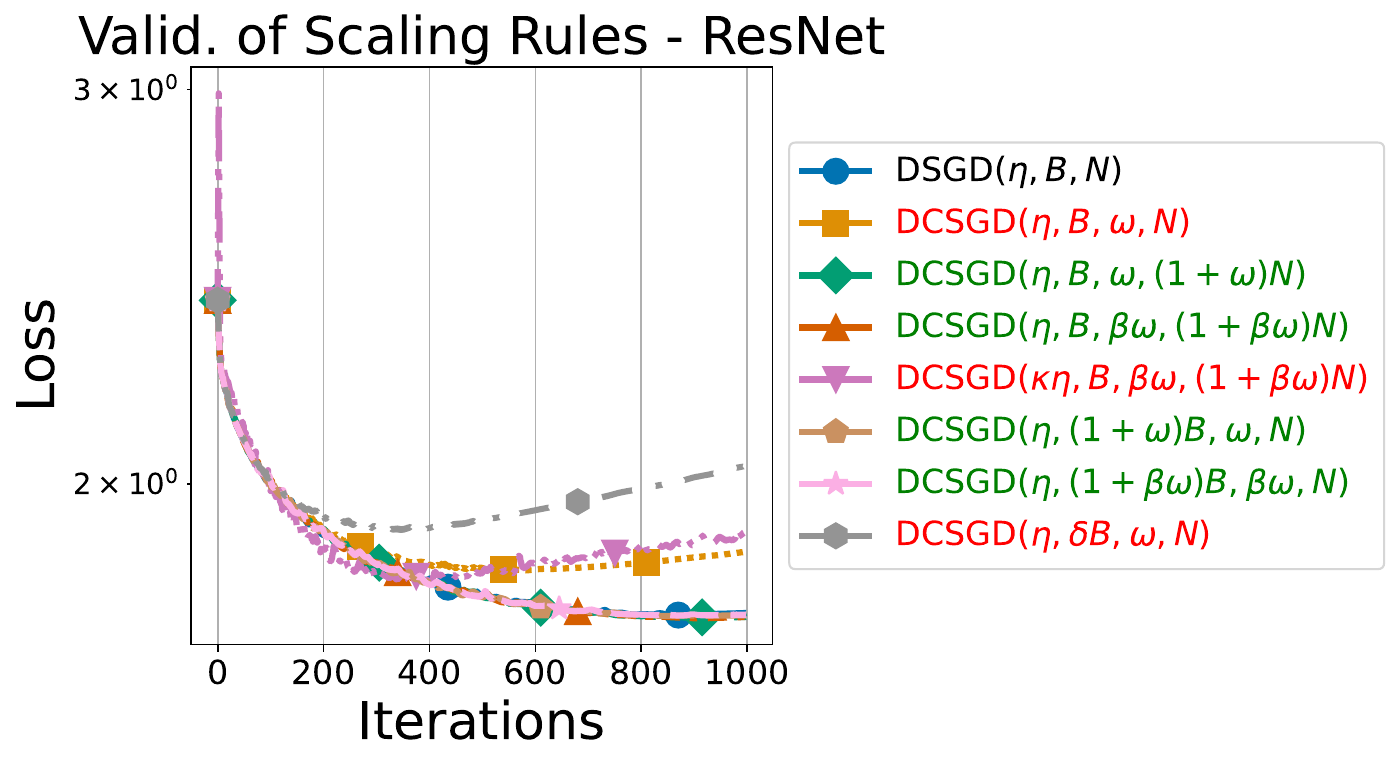}
    \end{tabular}

    \caption{Validation of Scaling Laws: Consistent with Proposition~\ref{dcsgd:prop:DCSGD_RecoverLaws_Main},  DCSGD runs with hyperparameters that follow the scaling laws listed in Table~\ref{dcsgd:tab:DCSGD_ScalingLaws} (marked in green in the legends) recover the performance of DSGD$(\eta, B, N)$. Those that do not (marked in red) fail to do so. On the left, we plot the training loss of a ViT for \textit{some} rules, while on the right we do the same for a ResNet. Details are in Appendix~\ref{dcsgd:app:Exper}.
    }%
    \label{dcsgd:fig:DCSGD_ScalLaw}%
\end{figure*}

\paragraph{Observations on convergence guarantees:}
\begin{enumerate}
    \item The \textcolor{PineGreen}{decay $e^{- 2 \mu \Delta t}$} of DCSGD is strictly slower than that of DSGD: $\Delta$ crucially depends on the average rate of compression $\overline{\omega}$, the condition number, and the number of clients. Specifically, \textbf{larger compression implies a slower convergence in comparison with DSGD}, which is exacerbated for ill-conditioned landscapes;
    \item $\Delta$ needs to be positive to ensure convergence, which imposes limitations on the hyperparameters. For example, $\eta < \frac{2 \mu N}{L^2 \overline{\omega}}$: More clients allow for a larger learning rate, but a larger compression rate or an ill-conditioned landscape restricts it. \textbf{Violating such prescriptions might lead to divergence} (See left panel of Figure~\ref{dcsgd:fig:DCSGD_Insights_App} for empirical validation);
    \item DCSGD enjoys a linear speedup: The asymptotic loss level in Theorem~\ref{dcsgd:thm:DCSGD_Convergence} \textbf{scales inversely to the number of clients $N$} and has an \textcolor{purple}{additional term $\overline{\omega \mathcal{L}_\sigma}$} w.r.t. DSGD (Theorem~\ref{dcsgd:thm:DSGD_Convergence}) which quantifies the nonlinear interaction between the compression and gradient noise. See the center-left and -right of Figure~\ref{dcsgd:fig:DCSGD_Insights_App} for empirical validation.
\end{enumerate}

\subsection*{Scaling Laws: Recovering DSGD Performance}

\vspace{0.2cm}

As seen above, when using the same learning rate $\eta$, batch size $B$, and $N$ clients, DCSGD is slower and reaches a worse asymptotic loss than DSGD. The SDE makes it possible to derive scaling laws that adjust the hyperparameters of DCSGD so as to \textit{recover} the asymptotic performance of DSGD. The following result shows these rules under the simplifying assumption that $\mathcal{L}_{\sigma_{i}} = \mathcal{L}_{\sigma} $, $\omega_i=\omega$, for $i\in[N]$, and $N \gg 1$. We defer to Proposition~\ref{dcsgd:prop:DCSGD_RecoverLaws} for the general cases. We validate some of these rules in Figure~\ref{dcsgd:fig:DCSGD_ScalLaw} for a ViT and a ResNet. See Appendix~\ref{dcsgd:ScalingRulesGPT2} for the validation on a 124M GPT-2 model.

\newpage

\begin{proposition}\label{dcsgd:prop:DCSGD_RecoverLaws_Main}
Let DCSGD$(\kappa \eta, \delta B, \beta \omega, \alpha N)$ run with batch size $ \delta B$, learning rate $\kappa \eta$, compression rates $\beta \omega$, and $\alpha N$ clients. Table~\ref{dcsgd:tab:DCSGD_ScalingLaws} shows scaling laws to recover the asymptotic performance of DSGD$(\eta, B, N)$:\footnote{For practical reasons, we only show those involving two hyperparameters while the other two are kept constant.}

\vspace{0.2cm}

\begin{table}[!ht]
    \centering
    \begin{tabular}{|c|c|}
        \hline
        \textbf{Scaling Law} & \textbf{Implication}\\
        \hline
        $\alpha = 1 + \beta \omega$ & CR $\uparrow \implies$ clients $\uparrow$\\
        \hline
        $\alpha = \kappa(1 + \omega)$ & LR $\uparrow \implies$ clients $\uparrow$\\
        \hline
        $\alpha = \frac{1 + \omega}{\delta}$ & BS $\downarrow \implies$ clients $\uparrow$\\
        \hline
        $\kappa = \frac{1}{1 + \beta \omega}$ & CR $\uparrow \implies$ LR $\downarrow$\\
        \hline
        $\delta = 1 + \beta \omega$ & CR $\uparrow \implies$ BS $\uparrow$\\
        \hline
        $\kappa = \frac{\delta}{1 +  \omega}$ & BS $\uparrow \implies$ LR $\uparrow$\\
        \hline
    \end{tabular}
    \vspace{0.2cm}
    \caption{Scaling Laws to \textit{recover} DSGD performance. For example, compression can be countered by increasing the number of clients (CR = Compression Rate, LR = Learning Rate, and BS = Batch Size).}
    \label{dcsgd:tab:DCSGD_ScalingLaws}
\end{table}

\end{proposition}

\paragraph{Observations on scaling laws:}

\begin{enumerate}
    \item In the absence of compression, the scaling laws all reduce to that of DSGD (See Proposition~\ref{dcsgd:prop:DSGD_ScalingLaws});
    \item For example, to achieve comparable performance between DSGD and DCSGD with compression factor $\omega$, the number of clients can be \textit{increased} to $(1 + \omega)N$. Alternatively, one can further \textit{increase} compression ($\textcolor{OrangeRed}{\beta}>1$) and compensate by \textit{increasing} the number of clients to $(1 + \textcolor{OrangeRed}{\beta}\omega)N$. Similarly, one can \textit{decrease} the learning rate to $\frac{\eta}{1+\omega}$, or \textit{increase} the batch size to $B(1 + \omega)$.
\end{enumerate}

\subsection{Distributed SignSGD}\label{dcsgd:sec:DSignSGD}

Now we derive an SDE for DSignSGD, a \textit{biased} compression method with update rule
\vspace{-0.1cm}
\begin{equation} \label{dcsgd:eq:DSignSGD_Discr_Update}
    x_{k+1} = x_{k} - \frac{\eta}{N}  \sum_{i=1}^{N} \sign(\nabla f_{\gamma_i} (x_k)).
\end{equation}

\vspace{-0.2cm}

This derivation reveals how \textit{sign} compression interacts with the gradient noise in determining the dynamics of DSignSGD. In particular, we focus on the role of the \textbf{level} of the gradient noise, e.g., standard deviation or scale, and of the \textbf{heaviness} of the tails of its distribution. This connects back to Chapter~\ref{chap:adaptive}, where sign-based normalization was studied in the single-node setting.

\begin{theorem}[Informal Statement of Theorem~\ref{dcsgd:thm:DSignSGD_SDE}]
\label{dcsgd:thm:DSignSGD_Theorem}
The SDE of DSignSGD is
{\small \begin{align}
    d X_t & = - \frac{1}{N} \sum_{i=1}^{N} \left( 1 - 2 \mathbb{P}(\nabla f_{\gamma_i} (X_t) <0) \right) dt + \sqrt{\frac{\eta}{ N}}\sqrt{\overline{\Sigma}(X_t)} dW_t,
\end{align}}\\
where $\overline{\Sigma}(x) := \frac{\sum_{i=1}^{N} \overline{\Sigma_i}(x)}{N} $, $ \overline{\Sigma_i}(x) = \E[\xi_{\gamma_i}(x)\xi_{\gamma_i}(x)^\top]$, and $\xi_{\gamma_i}(x):= \sign (\nabla f_{\gamma_i}(x)) - 1 + 2 \mathbb{P}(\nabla f_{\gamma_i}(x)<0)$ is the noise around $ \sign \left(\nabla f_{\gamma_i}(x) \right)$.
\end{theorem}

\begin{figure*}[ht]%
    \begin{tabular}{@{}cc@{}}
       \includegraphics[width=0.49\linewidth]{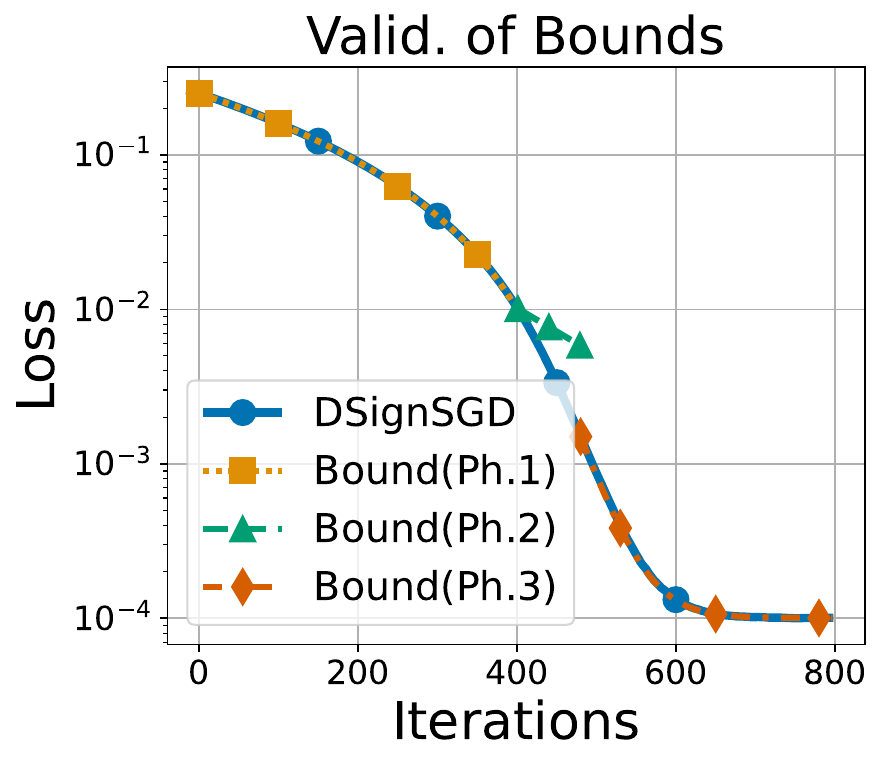}  & 
       \includegraphics[width=0.55\linewidth]{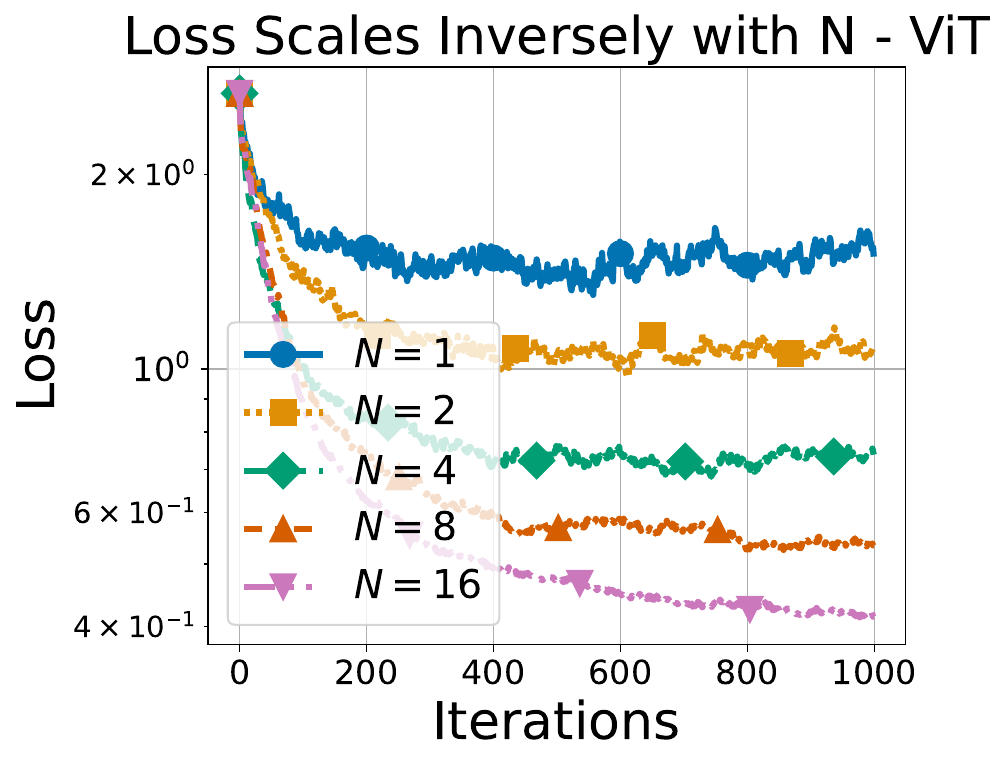}
    \end{tabular}
    
    \caption{Validation of Bounds: As prescribed by Theorem~\ref{dcsgd:thm:DSignSGD_Convergence}, the bounds match or dominate the empirical loss of DSignSGD on a quadratic convex function in all three phases ({\bf Left}); According to Theorem~\ref{dcsgd:thm:DSignSGD_Convergence}, DSignSGD achieves linear speedup: More clients imply lower loss ({\bf Right}); 
    }
\label{dcsgd:fig:DSignSGD_Insights}%
\end{figure*}

For interpretability reasons, we present a corollary with a flexible gradient noise assumption that interpolates between the Cauchy (\textbf{heavy}-tailed) and Gaussian (\textbf{light}-tailed) distributions: {\small $\nabla f_{\gamma_i}(x) = \nabla f(x) + \sqrt{\frac{\Sigma_i}{B}} Z_i$}, {\small $Z_i \sim t_{\nu}(0, I_d) $}, $\nu$ is the number of degrees of freedom, and scale matrices {\small $\Sigma_i= \diag(\sigma_{1,i}^2, \cdots, \sigma_{d,i}^2)$}. This allows us to \textbf{parse the dynamics of DSignSGD into three distinct phases} depending on the size of the signal-to-noise ratios {\small $Y^i_t := \sqrt{B} \Sigma_i^{-\frac{1}{2}} \nabla f(X_t)$}. This is visually supported in the bottom-right of Figure~\ref{dcsgd:fig:SDEs} on a convex quadratic function.

The following results involve several quantities, highlighted using colors for clarity: \textit{\textcolor{Rhodamine}{Pink}} indicates dependence on the degrees of freedom \(\textcolor{Rhodamine}{\nu}\), related to the concept of \textit{\textcolor{Rhodamine}{heaviness}} of the noise, while \textit{\textcolor{NavyBlue}{blue}} corresponds to the \textit{\textcolor{NavyBlue}{level}} of noise.

\begin{proposition} \label{dcsgd:prop:HSignSGD_three_phases}
For some constants $\mathbf{q}_{\mathbf{{\textcolor{Rhodamine}{\nu}}}}^{+}$, $\mathbf{q}_{\mathbf{{\textcolor{Rhodamine}{\nu}}}}^{-}$, $m_{\mathbf{{\textcolor{Rhodamine}{\nu}}}}$, $\ell_{\mathbf{{\textcolor{Rhodamine}{\nu}}}}$, and $\psi_{\mathbf{{\textcolor{Rhodamine}{\nu}}}}$ that depend on the degrees of freedom $\mathbf{{\textcolor{Rhodamine}{\nu}}}$,\footnote{See Proposition~\ref{dcsgd:prop:HSignSGD_three_phases_App} for their definition.} the dynamics of DSignSGD has three phases:

    \begin{enumerate} 
        \item \textbf{Phase~1:} If $ \left\vert Y^i_t  \right\vert>\psi_{\mathbf{{\textcolor{Rhodamine}{\nu}}}}$, the SDE coincides with the ODE of SignGD:
        \begin{equation} \label{dcsgd:sde:HSignSGD_ph1}
            d X_t = - \sign ( \nabla f(X_t)) dt;
        \end{equation}
        \item \textbf{Phase~2:}  If $ 1 < \left\vert Y^i_t \right\vert< \psi_{\mathbf{{\textcolor{Rhodamine}{\nu}}}}$ and $\overline{Y_t}:=\frac{\sum_{i=1}^N Y^i_t}{N}$:
        {\small $\mathbb{P}\left[ \lVert X_t - \E \left[ X_t \right] \rVert^2_2 > a \right] \leq \frac{\eta}{a} \left[ d - \frac{\sum_{i=1}^N \lVert  m_{\mathbf{{\textcolor{Rhodamine}{\nu}}}} Y^i_t + \mathbf{q}_{\mathbf{{\textcolor{Rhodamine}{\nu}}}}^{-} \rVert^2_2}{N} \right]$;}
        \item \textbf{Phase~3:} If {\small$ \left\vert Y^i_t \right\vert<1$}, the SDE is
        {\small
        \begin{align} \label{dcsgd:sde:HSignSGD_ph3}
            d X_t & = -  \ell_{\mathbf{{\textcolor{Rhodamine}{\nu}}}} \left(\frac{\sqrt{B}}{N} \sum_{i=1}^N \textcolor{NavyBlue}{\Sigma_i^{-\frac{1}{2}}} \right) \nabla f(X_t) dt  + \sqrt{\frac{\eta}{N}} \sqrt{I_d - \frac{\ell_{\mathbf{{\textcolor{Rhodamine}{\nu}}}}^2 B}{N} \sum_{i=1}^N \diag \left(\textcolor{NavyBlue}{\Sigma_i^{-\frac{1}{2}}} \nabla f(X_t) \right)^2} d W_t. \nonumber
        \end{align}
}

    \end{enumerate}
\end{proposition}

\vspace{-0.1cm}

\textbf{Observation on SDEs:}
\begin{enumerate}
    \item The behavior of DSignSGD depends on the size of the signal-to-noise ratios;
    \item In Phase~2 and Phase~3, the inverse of the \textcolor{NavyBlue}{level} of the noise $\textcolor{NavyBlue}{\Sigma_i^{-\frac{1}{2}}}$ premultiplies the gradient, thus \textbf{affecting the rate of descent}: The \textcolor{NavyBlue}{larger} the scale, the slower the dynamics. This is not the case for DCSGD, where the $\Sigma_i$ \textbf{only influence the diffusion term};
    \item The degrees of freedom $\mathbf{{\textcolor{Rhodamine}{\nu}}}$ of the Student's t parametrize the \textcolor{Rhodamine}{heaviness} of the tails of the noise distribution: The smaller $\mathbf{{\textcolor{Rhodamine}{\nu}}}$, the \textcolor{Rhodamine}{heavier} the tails and the smaller $m_{\mathbf{{\textcolor{Rhodamine}{\nu}}}}$ and $\ell_{\mathbf{{\textcolor{Rhodamine}{\nu}}}}$\footnote{For example, $\ell_{1} = \frac{2}{\pi}$, $\ell_{2} = \frac{1}{\sqrt{2}}$, and $\ell_{\infty} = \sqrt{\frac{2}{\pi}}$.} --- \textbf{\textcolor{Rhodamine}{Heavier} tails} imply that the average dynamics of $X_t$ is \textbf{slower} and exhibits \textbf{more variance}.
\end{enumerate}

To better understand the role of the noise, we need to study how its \textcolor{NavyBlue}{level} and \textcolor{Rhodamine}{heaviness} affect the dynamics of the expected loss. The tightness of these bounds is empirically verified on the left of Figure~\ref{dcsgd:fig:DSignSGD_Insights}.

\begin{theorem}\label{dcsgd:thm:DSignSGD_Convergence}
Let $f$ be $\mu$-strongly convex, $\tr(\nabla^2 f(x)) < \mathcal{L}_{\tau}$, $\Sigma_i \leq \sigma_{\text{max}, i}^2$, $S_t:=f(X_t) - f(X_*)$, and $\sigma_{\mathcal{H},j}$ be the harmonic mean of $\{(\sigma_{\text{max}, i})^j \}$. Then,
\begin{enumerate}
    \item In \textbf{Phase~1}, $S_t \leq \frac{1}{4} \left( \sqrt{\mu}t - 2 \sqrt{S_0}\right)^2$:  DSignSGD stays in this phase for at most $t_* = 2 \sqrt{\frac{S_0}{\mu}}$;
    \item In \textbf{Phase~2}, for $\Delta:=  m_{\mathbf{{\textcolor{Rhodamine}{\nu}}}} \sqrt{B}\textcolor{NavyBlue}{\sigma_{\mathcal{H},1}^{-1}} + \frac{\eta B \mu m_{\mathbf{{\textcolor{Rhodamine}{\nu}}}}^2}{2 N} \sigma_{\mathcal{H},2}^{-1}$, \\
    $$ \E[S_t] \leq S_0 e^{- 2 \mu \Delta t} +  \frac{\eta (\mathcal{L}_{\tau} - \mu d \hat{q}_{\mathbf{{\textcolor{Rhodamine}{\nu}}}}^2)}{2 N} \frac{1}{ 2 \mu \Delta} \left(1 - e^{- 2 \mu \Delta t}\right);$$
    \item In \textbf{Phase~3}, for $\Delta:=  \ell_{\mathbf{{\textcolor{Rhodamine}{\nu}}}} \sqrt{B} \textcolor{NavyBlue}{\sigma_{\mathcal{H},1}^{-1}} + \frac{\eta B \mu \ell_{\mathbf{{\textcolor{Rhodamine}{\nu}}}}^2}{2 N} \sigma_{\mathcal{H},2}^{-1}$, \\
    $$ \E[S_t] \leq S_0 e^{- 2 \mu \Delta t} +  \frac{\eta \mathcal{L}_{\tau}}{2 N} \frac{1}{ 2 \mu \Delta} \left(1 - e^{- 2 \mu \Delta t}\right).$$
\end{enumerate}
\end{theorem}

\paragraph{Observations on Convergence - PL:}
\begin{enumerate}
    \item The dynamics of Phase~1 ensures a steady decrease of $S_t$ independently of the noise, which triggers the emergence of Phase~2;
    \item During Phase~2 and Phase~3, the exponential decay of the loss strongly \textbf{depends on the noise distributional properties}: It scales inversely to the noise \textcolor{NavyBlue}{level $\sigma_{\mathcal{H},1}$} and proportionally to the \textcolor{Rhodamine}{heaviness}  of the tails $\ell_{\mathbf{{\textcolor{Rhodamine}{\nu}}}}$, meaning that \textcolor{NavyBlue}{larger} noise and \textcolor{Rhodamine}{heavier} tails imply a slower convergence;
    \item The asymptotic loss level \textbf{achieves a linear speedup with $N$}, scales inversely to $\ell_{\mathbf{{\textcolor{Rhodamine}{\nu}}}}$ and proportionally to $\textcolor{NavyBlue}{\sigma_{\mathcal{H},1}}$: More clients imply lower loss (see right of Figure~\ref{dcsgd:fig:DSignSGD_Insights}) while \textcolor{Rhodamine}{heavier} tails and \textcolor{NavyBlue}{larger} noise imply larger loss; see Section~\ref{dcsgd:sec:RoleofNoise} for a discussion and empirical validation.
\end{enumerate}

\newpage

The next theorem shows a general condition on the learning rate scheduler to ensure the convergence of DSignSGD for the general non-convex case. Interestingly, it sheds light on how DSignSGD reduces different gradient norms ($L^{\textcolor{purple}{\mathbf{1}}}$ and $L^{\textcolor{orange}{\mathbf{2}}}$) across different phases.

\vspace{0.5cm}

\begin{theorem}\label{dcsgd:thm:DSignSGD_Conv_LSmooth}
    Let $f$ be $L$-smooth, the learning rate scheduler $\eta_t$ s.t. $\phi^i_t = \int_0^t (\eta_s)^i ds$, $\phi^1_t \overset{t \rightarrow \infty}{\rightarrow} \infty$, $\frac{\phi^2_t}{\phi^1_t} \overset{t \rightarrow \infty}{\rightarrow} 0$, $\Sigma_i \leq \sigma_{\text{max}, i}^2$, and $S_0:=f(X_0) - f(X_*)$. Then,
    \vspace{0.15cm}
    \begin{enumerate}
        \item In \textbf{Phase~1}, $\lVert \nabla f\left(X_{\Tilde{t}^1}\right)\rVert_{\textcolor{purple}{\mathbf{1}}} \leq \frac{S_0}{\phi_t^1} \overset{t \rightarrow \infty}{\rightarrow} 0$;
        \vspace{0.15cm}
        \item In \textbf{Phase~2},
        \begin{align}
        & \E \lVert \nabla f\left(X_{\Tilde{t}^{(1,2)}}\right)\rVert_{\textcolor{orange}{\mathbf{2}}}^2 + \frac{\hat{q}_{\mathbf{{\textcolor{Rhodamine}{\nu}}}}  \textcolor{NavyBlue}{\sigma_{\mathcal{H},1}}}{m_{\mathbf{{\textcolor{Rhodamine}{\nu}}}} \sqrt{B} } \E \lVert \nabla f\left(X_{\Tilde{t}^{(2,2)}}\right)\rVert_{\textcolor{purple}{\mathbf{1}}} \le \frac{ \textcolor{NavyBlue}{\sigma_{\mathcal{H},1}}}{\phi^1_t m_{\mathbf{{\textcolor{Rhodamine}{\nu}}}} \sqrt{B}} \left( S_0 + \frac{\eta L d \phi_t^2}{2 N} \right) \overset{t \rightarrow \infty}{\rightarrow} 0;
    \end{align}
    \vspace{0.15cm}
        \item In \textbf{Phase~3}, $  \E \lVert \nabla f\left(X_{\Tilde{t}^{3}}\right)\rVert_{\textcolor{orange}{\mathbf{2}}}^2$ is smaller than
        \begin{equation}
         \frac{ \textcolor{NavyBlue}{\sigma_{\mathcal{H},1}}}{\phi^1_t \ell_{\mathbf{{\textcolor{Rhodamine}{\nu}}}} \sqrt{B}} \left( S_0 + \frac{\eta L d \phi_t^2}{2 N} \right) \overset{t \rightarrow \infty}{\rightarrow} 0.
    \end{equation}
    \end{enumerate}
Above, $\Tilde{t}^1$, $\Tilde{t}^{(1,2)}$, $\Tilde{t}^{(2,2)}$, and $\Tilde{t}^3$ are random times with distribution $\frac{\eta_t}{\phi^1_t}$.
\end{theorem}

\vspace{0.15cm}

\paragraph{Observations on Convergence - Non-convex:}

\vspace{0.15cm}

\begin{enumerate}
    \item DSignSGD \textbf{implicitly} minimizes the $L^{\textcolor{purple}{\mathbf{1}}}$ norm of the gradient in Phase~1, a linear combination of $L^{\textcolor{purple}{\mathbf{1}}}$ and $L^{\textcolor{orange}{\mathbf{2}}}$ norms in Phase~2, and transitions to optimizing the $L^{\textcolor{orange}{\mathbf{2}}}$ norm in Phase~3;
    \vspace{0.15cm}
    \item \textcolor{NavyBlue}{Large} and \textcolor{Rhodamine}{heavy} noise slow down the convergence;
    \vspace{0.15cm}
    \item Note that \citep{safaryan2021signsgd} derived convergence guarantees for a mixture of $L^{\textcolor{purple}{\mathbf{1}}}$ and $L^{\textcolor{orange}{\mathbf{2}}}$ norms. This mixture reduces to a rescaled $L^{\textcolor{purple}{\mathbf{1}}}$ norm when the gradients are large (similarly to Phase~1 here) and to a rescaled $L^{\textcolor{orange}{\mathbf{2}}}$ norm when the gradients are small (as in Phase~3 here). However, the rates derived here reveal \textit{exactly} how all parameters affect the rate while in \citep{safaryan2021signsgd} these dependencies are \textit{hidden} in the mixed norm.
\end{enumerate}

We conclude by observing that \textit{not all biased compressors} can handle heavy-tailed noise, for example, Top-$k$ also fails, while a slight modification is promising --- See Figure~\ref{dcsgd:fig:Topk}.

\newpage

\begin{figure*}[ht]%
    \begin{tabular}{cc}
       \includegraphics[width=0.55\linewidth]{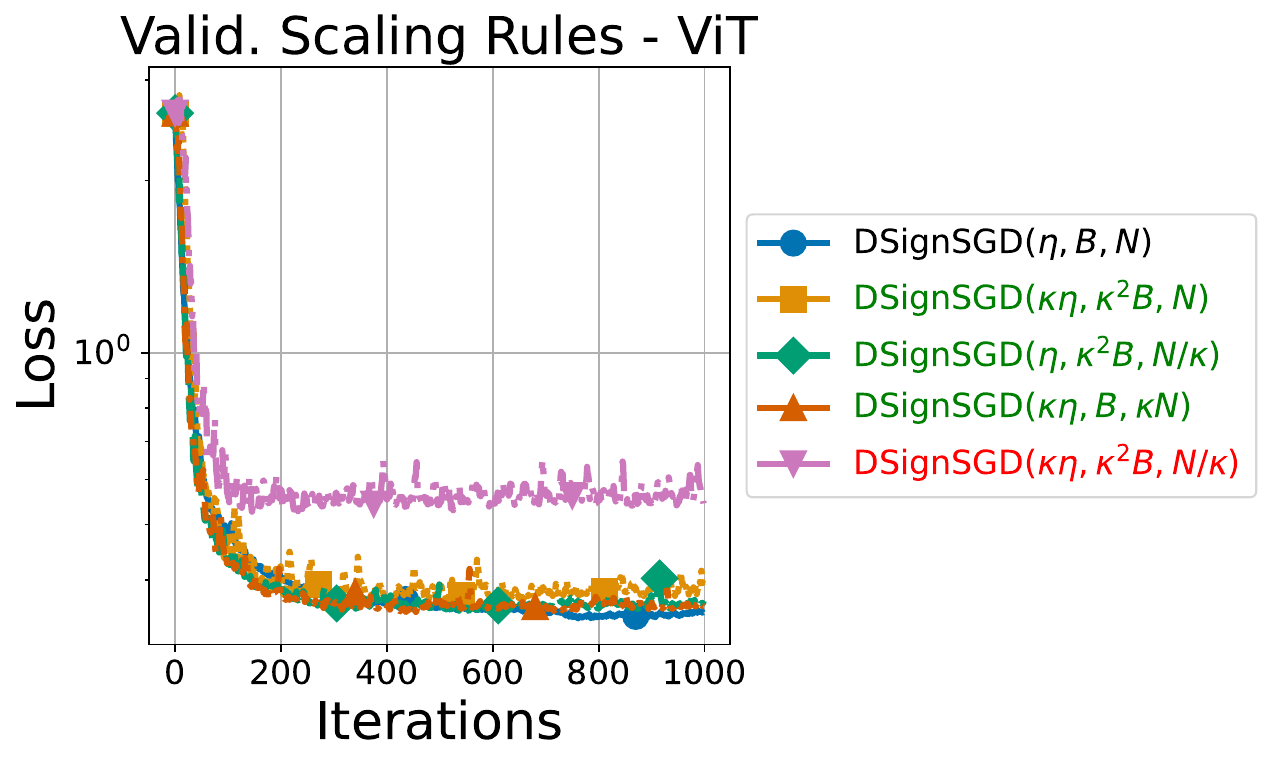}  & 
       \includegraphics[width=0.55\linewidth]{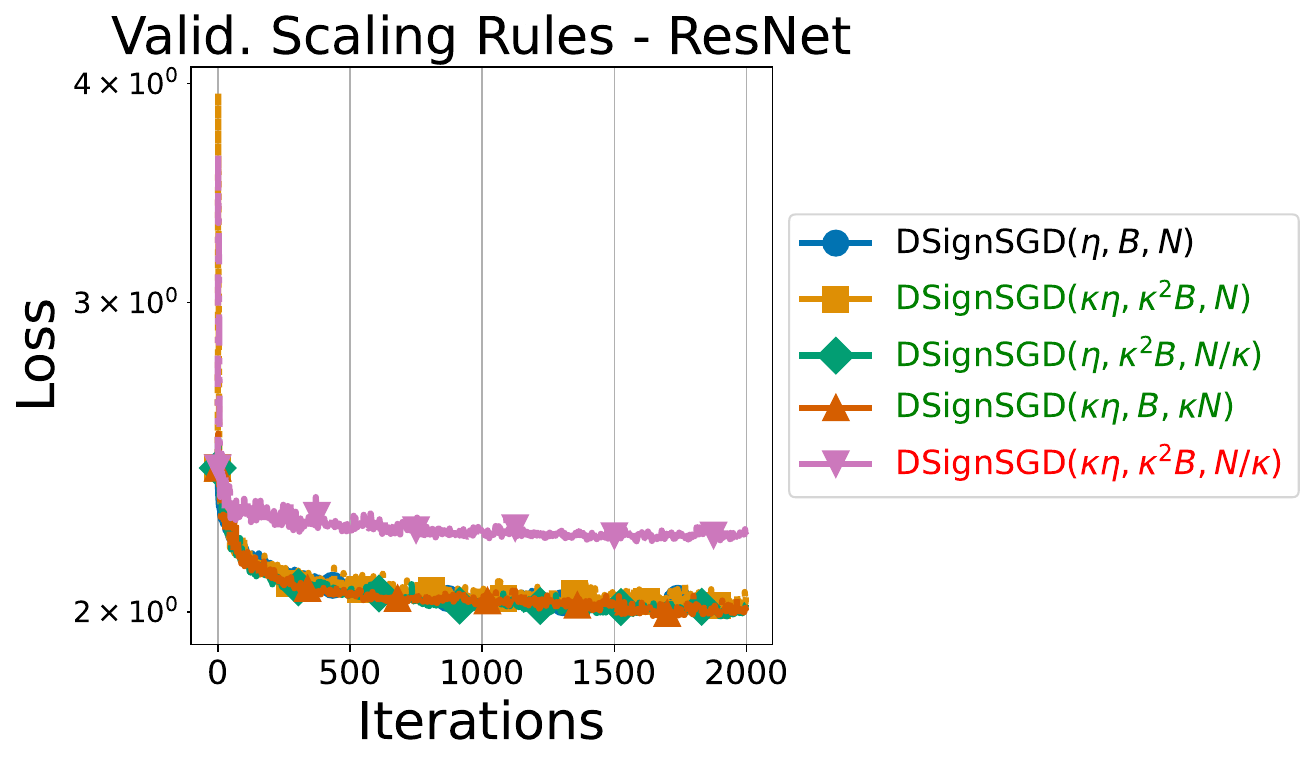}
    \end{tabular}
    \caption{Validation of Scaling Laws: Consistent with Proposition~\ref{dcsgd:prop:DSignSGD_ScalingLaws}, DSignSGD runs with hyperparameters that follow the scaling law (in green in the legends) recover the performance of DSignSGD$(\eta, B, N)$. The runs that do not (in red) fail to do so. On the left, we plot the training loss of a ViT for \textit{some} rules, while on the right we do the same for a ResNet. Details in Appendix~\ref{dcsgd:app:Exper}.
    }%
    \label{dcsgd:fig:DSignSGD_ScalLaw}%
\end{figure*}

\subsection*{Scaling Laws: Preserving Performance}

Under the simplifying assumption that $N \gg 1$, the following result gives the observable-preserving scaling law for DSignSGD, while Proposition~\ref{dcsgd:prop:DSignSGD_ScalingLaws} presents the general cases. We validate some rules in Figure~\ref{dcsgd:fig:DSignSGD_ScalLaw} on a ViT and a ResNet. See Appendix~\ref{dcsgd:ScalingRulesGPT2} for the validation on a 124M GPT-2.

\vspace{-0.3cm}

\begin{proposition}\label{dcsgd:prop:DSignSGD_ScalingLaws_Main}
Let the batch size be {\small $ \delta B$}, learning rate {\small $\kappa \eta$}, {\small $\alpha N$} clients, and {\small $N \gg 1$}. The scaling law to preserve the performance independently of of {\small $\delta$}, {\small $\kappa$}, {\small $\alpha$}, is {\small $\frac{\kappa}{\alpha \sqrt{\delta}}=1$}.
\end{proposition}

\vspace{-0.3cm}

\paragraph{Observations:}

\begin{enumerate}
    \item If $\alpha=1$, this rule is the Adam scaling law of \citet{compagnoni2025adaptive};
    \item For example, while preserving the performance of DSignSGD run with $\eta$, $B$, and $N$, one can increase the batch size to $\kappa^2 B$, the learning rate to $\kappa \eta$, and keep $N$ clients. Alternatively, keep the learning rate at $\eta$ but increase the batch size to $\kappa^2 B$ and decrease the number of clients down to $\frac{N}{\kappa}$.
\end{enumerate}

\textbf{Stationary Distribution.} As in previous chapters, the stationary distribution characterizes the behavior of the SDE near convergence. Proposition~\ref{dcsgd:prop:HSignSGD_StaDistr_App}, gives the stationary distribution of DSignSGD: The main takeaway is that \textbf{the covariance matrix of the iterates scales linearly in the noise level}. In contrast, Proposition~\ref{dcsgd:prop:DCSGD_StaDistr_App} shows that the scaling is \textbf{quadratic} for DCSGD with $k$-Sparsification. This comparison is empirically validated in Figure~\ref{dcsgd:fig:StatDistr}.

\vspace{-0.3cm}

\section{Heavy and Large Noise}\label{dcsgd:sec:RoleofNoise}

\begin{figure}[ht]%
   \centering

    \subfloat{{\includegraphics[width=0.49\linewidth]{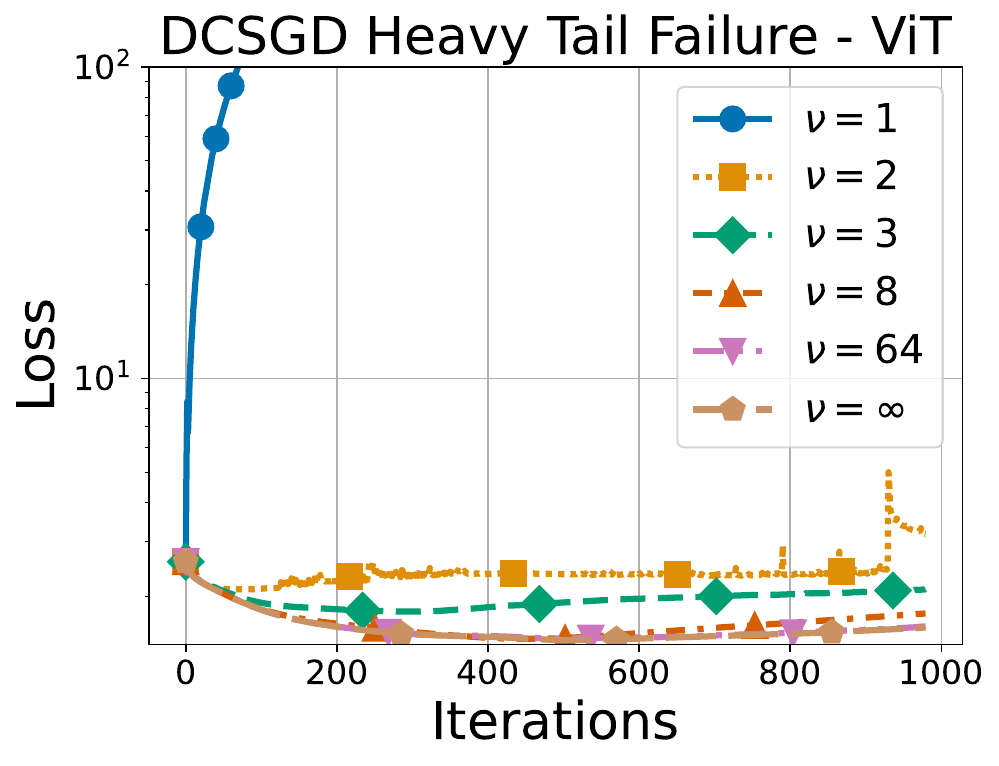} }}%
    \subfloat{{\includegraphics[width=0.49\linewidth]{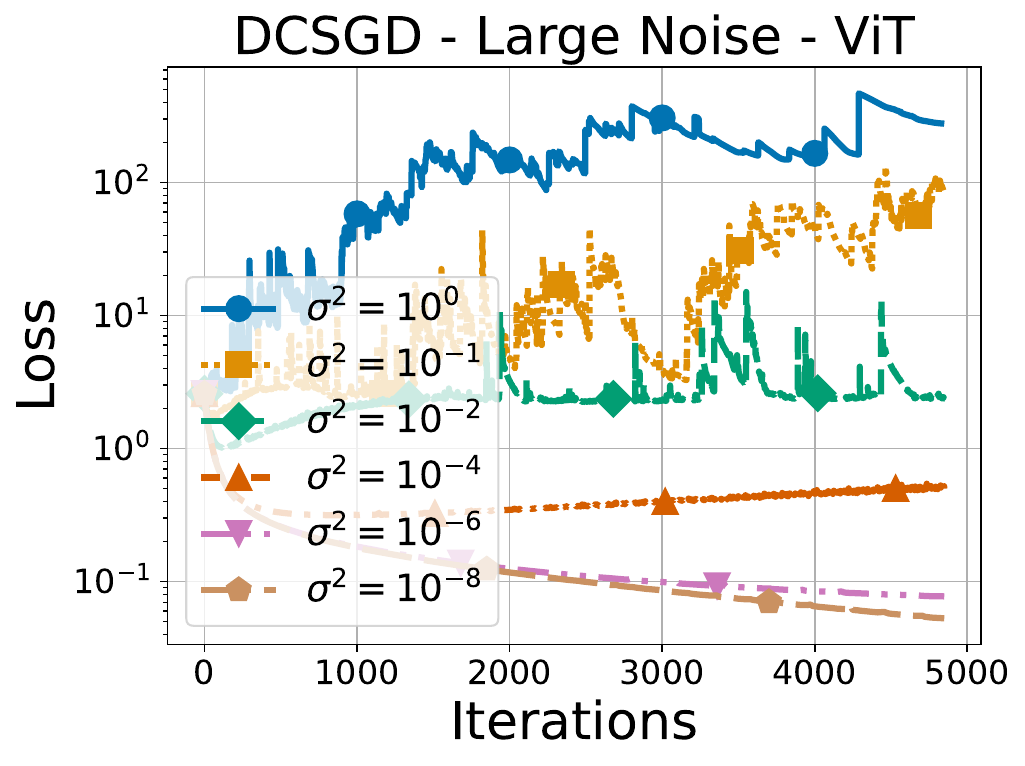} }} \\
    \subfloat{{\includegraphics[width=0.49\linewidth]{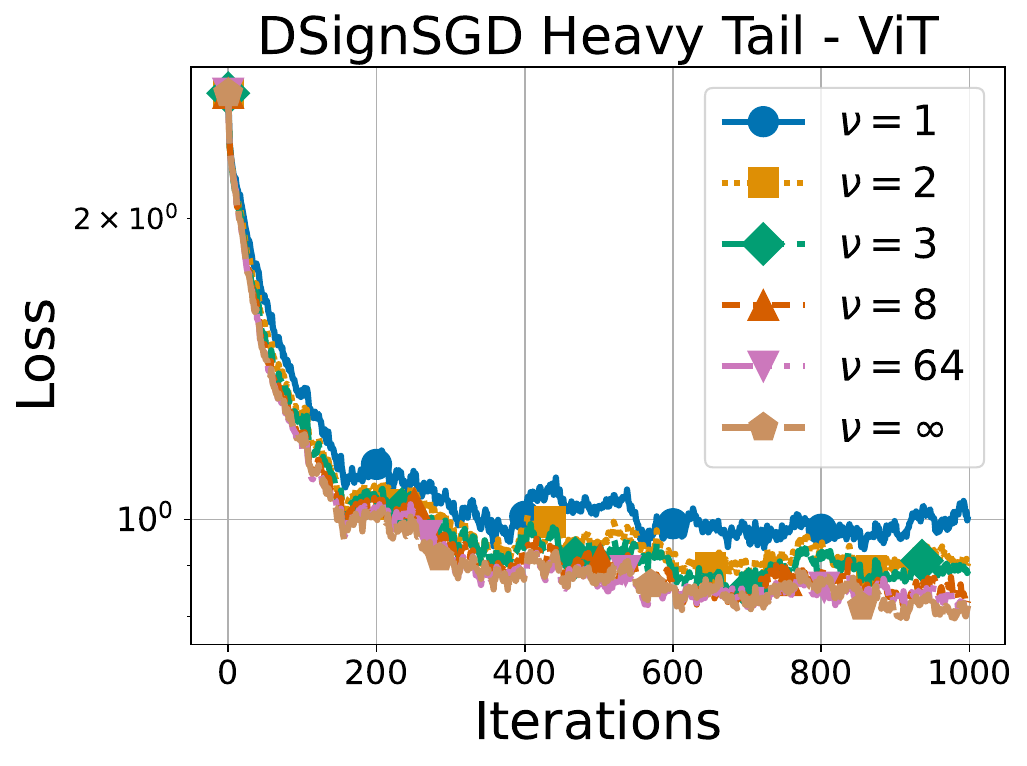} }}%
    \subfloat{{\includegraphics[width=0.49\linewidth]{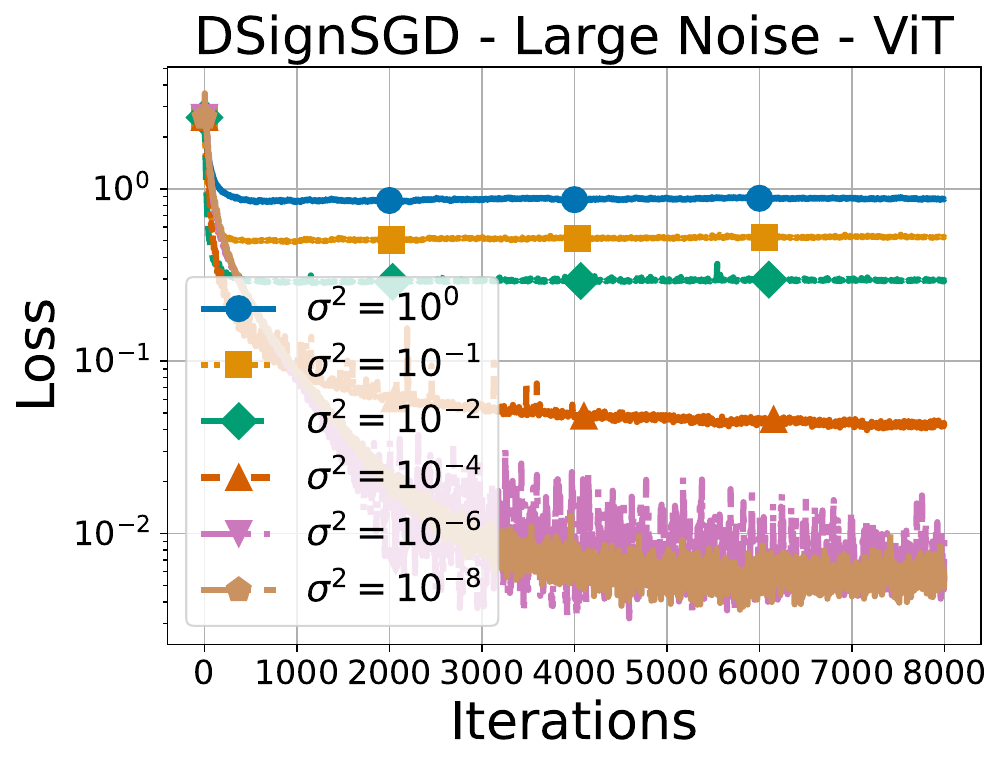} }}%
    \caption{Empirical validation of the insights derived from Theorem~\ref{dcsgd:thm:DCSGD_Convergence} and Theorem~\ref{dcsgd:thm:DSignSGD_Convergence}: i) DCSGD cannot handle \textcolor{Rhodamine}{heavy} noise - The loss diverges if $\nu=1$ and is non-stationary if $\nu=2$ ({\bf Upper-Left}); ii) The loss diverges more and more for \textcolor{NavyBlue}{larger} noise ({\bf Upper-Right}); DSignSGD converges even when the noise is \textcolor{Rhodamine}{heavy}, although \textcolor{Rhodamine}{heavier} noise implies less optimality ({\bf Bottom-Left}); DSignSGD never diverges even when noise becomes increasingly \textcolor{NavyBlue}{larger} ({\bf Bottom-Right}).}%
    \label{dcsgd:fig:ComparisonLargeNoise_ViT}%
\end{figure}

This section collects the consequences of the preceding bounds regarding the behavior of D(C)SGD and DSignSGD w.r.t. how \textcolor{Rhodamine}{heavy}, i.e., how \textcolor{Rhodamine}{heavy-tailed} the noise is, and its \textcolor{NavyBlue}{level}, i.e., its \textcolor{NavyBlue}{standard deviation or scale}. The validation injects Gaussian or Student's t-distributed noise on the full gradient of a ViT trained on MNIST.

Theoretically and practically, \textbf{DCSGD diverges if the noise is heavy-tailed}, i.e., does not admit bounded first or second moments (upper-left of Figure~\ref{dcsgd:fig:ComparisonLargeNoise_ViT}). Provided that the noise admits a finite second moment, as per Theorem~\ref{dcsgd:thm:DCSGD_Convergence}, DCSGD converges to an asymptotic loss level that scales \textbf{quadratically} with the noise level $\sigma$: The upper-right of Figure~\ref{dcsgd:fig:ComparisonLargeNoise_ViT} shows this on a ViT while Figure~\ref{dcsgd:fig:ComparisonLargeNoise_Quadratics} validates the tightness of the bounds derived in Theorem~\ref{dcsgd:thm:DCSGD_Convergence} on a quadratic convex function for several noise levels.

In contrast, Theorem~\ref{dcsgd:thm:DSignSGD_Convergence} shows that \textbf{DSignSGD converges even if the noise has an unbounded expected value}. In particular, the tail heaviness influences both the convergence speed and the asymptotic loss level: \textbf{Heavier and larger} noise implies a \textbf{slower convergence} to a \textbf{larger} asymptotic level (bottom-left of Figure~\ref{dcsgd:fig:ComparisonLargeNoise_ViT}). Additionally, the asymptotic loss level of DSignSGD scales (approximately) \textbf{linearly} with the noise level: The bottom-right of Figure~\ref{dcsgd:fig:ComparisonLargeNoise_ViT} shows this on a ViT while Figure~\ref{dcsgd:fig:ComparisonLargeNoise_Quadratics} demonstrates the tightness of the bounds derived in Theorem~\ref{dcsgd:thm:DSignSGD_Convergence} on a quadratic convex function for several noise levels.

\section{Conclusion}\label{dcsgd:sec:Conclusions}

This chapter studied compression as a transformation of stochastic dynamics in distributed learning. Starting from the uncompressed DSGD baseline, the SDEs separate the contributions of client averaging, mini-batch noise, and communication compression. For DSGD, the model recovers the expected linear speedup with the number of clients and gives the reference scaling law involving learning rate, batch size, and $N$.

For DCSGD, the drift remains the same as in DSGD because the compressor is unbiased, but the diffusion is enlarged by a compression-induced term. This explains why DCSGD converges more slowly than DSGD, why the admissible learning-rate range becomes more restrictive as compression increases, and why the asymptotic loss contains an additional interaction term between compression and gradient noise. In particular, when the noise level grows, the loss floor scales quadratically, and when the noise is sufficiently heavy-tailed, DCSGD can fail to converge.

For DSignSGD, the sign compressor changes the picture. The sign map biases and normalizes the communicated update, causing the noise level to enter the effective drift and therefore the convergence speed. Larger or heavier-tailed noise slows the motion, but the resulting asymptotic loss and stationary covariance scale only linearly with the noise level in the regimes studied. This is the distributed analogue of the normalization mechanism seen in Part~\ref{part:adaptivity}, but now it arises from communication compression rather than from choosing an adaptive optimizer. The analysis also shows that DSignSGD achieves linear speedup with the number of clients and can remain stable even when the noise has no bounded expected value, whereas an unbounded variance already causes difficulties for DCSGD.

The SDEs further yield scaling laws for compressed distributed training. For DCSGD, the laws show how to compensate for compression by adjusting the number of clients, batch size, or learning rate so as to recover the asymptotic performance of uncompressed DSGD. For DSignSGD, the corresponding law preserves the performance of the sign-compressed method itself. The empirical results on MLPs, ResNets, ViTs, and GPT-2 validate these predictions and confirm that the drift--diffusion comparison translates back to the discrete algorithms.

Thus, the chapter establishes the first half of Part~\ref{part:compression}: compression is not merely a bandwidth-saving device, but a noise-shaping operation. Unbiased compression amplifies stochastic fluctuations while preserving the mean, whereas sign compression changes the mean motion through normalization and gains robustness in high-noise regimes. Chapter~\ref{chap:l0l1} keeps the distributed and compressed setting but asks a sharper methodological question: when the loss is only $(L_0,L_1)$-smooth and stability becomes the main observable, are classical first-order SDEs still sufficient, or must the SDE itself be corrected to preserve the relevant discrete-time stability threshold?


\chapter[(L0,L1)-Smoothness: Beyond Classical Smoothness]{\texorpdfstring{$(L_0,L_1)$}{(L0,L1)}-Smoothness: Beyond Classical Smoothness}
\label{chap:l0l1}

\noindent\hfill
\begin{minipage}{0.70\textwidth}
\small\itshape \setlength{\parskip}{0.45em}

\textnormal{\hfill ICLR 2025. A question from Eduard.}

\medskip

\textnormal{\textbf{Eduard:}} ``Can you do this?''

\textnormal{\textbf{Me:}} ``Let us try!''

\textnormal{\hfill Two hours later, we went for lunch.}

\medskip

\textnormal{\hfill A few days later, twelve hours above Asia:}

\textnormal{\textbf{Me:}} ``Yes, I can.''
\end{minipage}

\vspace{1.25em}
Chapter~\ref{chap:compression} showed that compression is not a neutral communication device: it reshapes the stochastic dynamics seen by the server. In particular, unbiased compression preserves the mean update but can amplify the diffusion, while sign compression normalizes the communicated direction and is therefore more robust in high-noise regimes. This chapter closes Part~\ref{part:compression} by revisiting the same distributed and compressed setting under a more demanding lens: the loss is no longer assumed to satisfy a global $L$-smoothness condition, and the batch noise is allowed to follow affine-variance or heavy-tailed models.

The classical $L$-smoothness assumption---a uniform Lipschitz bound on the gradient---is mathematically convenient, but often too rigid for modern deep learning losses. A more realistic model is $(L_0,L_1)$-smoothness, where the Hessian norm is allowed to grow with the gradient norm. In this regime, stability is no longer governed by a single global smoothness constant. The admissible stepsize can shrink in steep regions of the landscape, and whether an optimizer remains stable depends on the local interaction between curvature, noise, compression, and normalization.

This makes the chapter the methodological pivot of the thesis. In the preceding chapters, SDEs were used to expose drift, diffusion, regularization effects, stationary behavior, privacy--utility trade-offs, and scaling laws. Here, the observable of interest is different: the learning-rate restriction that determines whether the discrete optimizer is stable. The chapter shows that classical continuous-time models can be misleading for this purpose, especially under $(L_0,L_1)$-smoothness, where stability may depend on the current scale of the gradient rather than on a single global constant.

Rather than abandoning the SDE viewpoint, the chapter adapts it to the stability question. The resulting stability-corrected SDEs retain the loss-expansion terms that determine discrete-time stability, leading to normalization conditions for DCSGD and explaining why DSignSGD inherits robustness from its sign-compressed update. In this sense, the chapter not only extends Chapter~\ref{chap:compression}; it also clarifies how the SDE methodology must be adapted when the phenomenon under investigation is stability.

\begin{guidingbox}
\textbf{Question.} How should SDE models be modified to remain predictive under $(L_0,L_1)$-smoothness?

\textbf{Answer.} Under $(L_0,L_1)$-smoothness, the admissible stepsize is controlled by gradient size, curvature, noise growth, and compression. The SDE model must therefore preserve the stability mechanism that determines the discrete learning-rate threshold. This yields a normalization condition for DCSGD determined by compression, affine noise growth, and the $(L_0,L_1)$ constants. DSignSGD, by contrast, inherits the required normalization from the sign-compressed update itself.

\textbf{Reader payoff.} The chapter clarifies the limits of the SDE viewpoint and how to repair them. The reader learns that the right continuous-time model depends on the phenomenon one wants to study: weak moment matching can be enough for finite-time statistics or scaling laws, but stability requires an SDE whose drift also preserves the discrete loss-expansion terms that control the learning-rate threshold.
\end{guidingbox}

\paperbasedon{Monzio Compagnoni et al., \textit{On the Interaction of Batch Noise, Adaptivity, and Compression under $(L_0,L_1)$-Smoothness: An SDE Approach} (ICML 2026)}{Appendix~\ref{app:l0l1}}
\section{Introduction}\label{l0l1:sec:Introduction}

Distributed stochastic gradient methods are the workhorse of modern large-scale learning, but their behavior is rarely governed by a single source of randomness or distortion. Mini-batches reduce computational cost, yet they replace the full gradient with a noisy estimate; in modern non-convex problems, this noise may be non-vanishing at convergence and can even display heavy-tailed behavior~\citep{simsekli2019tailindex}, affecting convergence, stability, and generalization. In distributed systems, the gradients computed by different clients must then be communicated to a server, and sending them in full precision can become prohibitively expensive. Compression schemes such as sparsification, quantization, and sign-based communication reduce this cost, but they also change the update by introducing bias, additional variance, or normalization effects~\citep{alistarh2017qsgd}. Finally, many successful optimizers, including Adam, AdaGrad, and SignSGD, explicitly normalize or adapt the update direction. Such adaptivity is empirically useful in noisy or ill-conditioned regimes~\citep{safaryan2021signsgd,staib2019escaping}, but its interaction with distributed compression and with the statistical structure of gradient noise is still not fully understood.

Despite substantial work studying each component separately, their \emph{joint} interplay remains underexplored, especially under realistic assumptions on the loss landscape. Most theoretical results rely on \emph{$L$-smoothness}, i.e., the assumption that the gradient of the objective function is globally Lipschitz continuous~\citep{bubeck2015convex}. Equivalently, when the objective is twice differentiable,
\[
    \|\nabla^2 f(x)\|_2 \le L \qquad \text{for all } x \in \R^d .
\]
This assumption is extremely useful: it gives a uniform descent lemma, a global stepsize scale, and clean stability conditions such as the familiar restriction that gradient descent must use a learning rate below a constant proportional to $1/L$. However, the same convenience also makes the assumption too rigid for many deep learning losses. In large non-convex models, curvature is not well described by a single global constant. Some regions may be nearly flat, while others may be steep and highly curved; a global $L$ either becomes overly pessimistic or fails to capture the geometry that actually determines whether a step is stable.

The $(L_0,L_1)$-smoothness condition was introduced to relax this picture~\citep{zhang2019gradient}. Instead of requiring a uniform Hessian bound, it allows the curvature to grow affinely with the gradient norm:
\[
    \|\nabla^2 f(x)\|_2 \le L_0 + L_1 \|\nabla f(x)\|_2 .
\]
Thus, in regions where the gradient is small, the landscape behaves like an $L_0$-smooth function, while in steep regions the admissible curvature can grow with the size of the gradient. This better matches the intuition that the local scale of the landscape changes during training. It also changes the stability problem: the stepsize is no longer governed only by a single global smoothness constant, but by the current gradient size and by how the update interacts with the local curvature. This is precisely where normalization becomes a natural condition for convergence: If the update direction can become too large in steep regions, then stable training may require the update itself to be normalized or rescaled.

The smoothness model is only one side of the issue. The other is the structure of the stochastic noise. Classical stochastic optimization often assumes bounded variance, but this can be too restrictive for modern training as well. Mini-batch noise can scale with the gradient norm, leading to affine-variance models, and empirical work has reported heavy-tailed behavior in deep learning gradients~\citep{simsekli2019tailindex}. In a distributed setting, these effects are further compounded by client averaging and communication compression. Unbiased compressors, such as sparsification and quantization, preserve the mean update but add variance; sign-based compressors introduce bias but also normalize the communicated direction~\citep{alistarh2017qsgd,safaryan2021signsgd}. Therefore, under $(L_0,L_1)$-smoothness, the stability of a distributed optimizer depends simultaneously on the landscape regularity, the growth of the gradient noise, the compression rate, and the degree of normalization in the update.

This is the point at which the analysis of Chapter~\ref{chap:compression} has to be revisited. There, DCSGD and DSignSGD were studied as two ways of transforming the stochastic update through compression, and the SDEs separated the effects of mini-batch noise, client averaging, and compression noise. In this chapter, we keep the same distributed compressed algorithms, but place them under the relaxed assumptions described above: the loss may be only $(L_0,L_1)$-smooth, and the noise may grow with the gradient norm or have heavy tails. The natural question is whether the continuous-time models used so far are still sufficient in this more realistic regime. Since the main focus is now not only the asymptotic loss or scaling laws, but the learning-rate restriction that keeps the discrete optimizer stable, the answer depends on whether the SDE preserves the stability mechanism of the discrete update.

\paragraph{A note on modeling.}
The use of SDEs in this chapter requires a small shift in perspective. As discussed in Chapter~\ref{chap:background}, an SDE should be understood as a model of an optimizer, not as a universal replica of its discrete trajectory. Its value depends on the phenomenon it is meant to study. In the previous chapters, the relevant observables were quantities such as asymptotic loss, stationary behavior, privacy--utility trade-offs, or hyperparameter scalings. Here, the focus is different: we care about the learning-rate restriction that determines whether the discrete optimizer remains stable.

This distinction matters because a continuous-time model can be accurate for one purpose and misleading for another. In particular, a model that correctly matches finite-time moments may still fail to encode the stepsize threshold beyond which the discrete algorithm diverges. Such a model is not ``wrong'' in an absolute sense; rather, it is incomplete for the stability question studied here. This is the sense in which modeling is question-dependent. A useful model is a deliberately simplified mathematical surrogate that captures the mechanism relevant to the question at hand. An analogy comes from physics: General Relativity is extraordinarily predictive for macroscopic gravity and spacetime geometry, but it is not a quantum theory. Conversely, quantum mechanics is the appropriate model for many microscopic phenomena, but it does not describe gravity as spacetime curvature. Both theories are useful because each preserves the structure relevant to its own regime. Similarly, different SDE models may be appropriate for different optimizer properties. In this chapter, we therefore prioritize \emph{stability fidelity}: the continuous-time model must retain the discrete loss-expansion terms that control the admissible learning-rate region.

\paragraph{Why classical SDE models are not enough for this stability question.} Following the standard approach, we first considered \emph{first-order} SDEs, which are naturally well-suited to handle a broad range of noise models, e.g., Gaussian, affine, or even heavy-tailed, and historically led to new conceptual~\citep{Su2014nesterov} and practical~\citep{jastrzkebski2017three} insights. However, these models can be misleading: As we prove in Section~\ref{l0l1:sec:fail1}, they do not prescribe the learning-rate constraint visible in the discrete method and can suggest convergence in settings where the discrete iteration is unstable. A natural next step is to move to the \emph{second-order} model from the literature~\citep{li2017stochastic}. As we show in Section~\ref{l0l1:sec:fail2}, this still does not resolve the stability issue: in the examples below, it can predict faster decay as the stepsize increases, even in regimes where the discrete SGD iteration diverges. Beyond this, neither of these models captures the more subtle mechanisms that arise under $(L_0,L_1)$-smoothness, where \textit{no universal stepsize can guarantee stability uniformly across initializations}.

\newpage

\paragraph{Stability-corrected SDEs.} To address this, we derive \emph{stability-corrected} SDE models by modifying the drift to carefully include curvature-dependent information. The resulting models are \emph{first-order weak approximations} which correctly encode the stability thresholds and align closely with the dynamics of their respective optimizers.

We develop a comprehensive analysis of DCSGD and DSignSGD under $(L_0,L_1)$-smoothness with flexible gradient noise assumptions encompassing affine variance and heavy-tailed noise. In settings already examined in the literature, such as $(L_0,L_1)$-smoothness with affine variance,\footnote{This setting is studied for Normalized SGD and AdaGrad~\citep{faw2023beyond,wang2023convergence,chen2023generalized}, \textbf{and not} for DCSGD or DSignSGD.} our results are consistent with established findings. In previously unexplored regimes, where $(L_0,L_1)$-smoothness, affine variance, heavy-tailed noise, and gradient compression are brought together under a unified framework, our analysis provides novel insights that advance the understanding of the interaction of these factors.

\vspace{-0.2cm}

\paragraph{What this chapter does.}
The chapter's role can be read at three levels. Conceptually, it identifies concrete ways in which classical first- and second-order SDE models can fail to capture the discrete-time stepsize restrictions that determine stability. This makes the chapter different from the preceding applications of the SDE toolkit: the issue is not only to model average motion and stochastic fluctuations, but to preserve the stability threshold that the discrete optimizer must satisfy.

Technically, the chapter derives stability-corrected continuous-time models under $(L_0,L_1)$-smoothness. These are first-order SDE models in the weak-approximation sense, but their drift is chosen so that the learning-rate restrictions and stability thresholds are correctly encoded. Using these models, we then analyze DCSGD and DSignSGD under noise assumptions that go beyond the standard bounded-variance setting: affine-variance noise for DCSGD and heavy-tailed noise for DSignSGD.

Practically, the resulting bounds explain how much normalization is needed to stabilize DCSGD. The required normalization is not arbitrary; it is determined by the compression rate, the structure of the gradient noise, and the $(L_0,L_1)$ constants of the loss. In contrast, DSignSGD inherits a normalization effect from the sign-compressed update itself, and the analysis shows that it converges even under heavy-tailed noise with standard assumptions on the learning-rate scheduler.

%
\begin{table*}[t]
\centering
\caption{Comparison of existing convergence results for stochastic methods applied to $(L_0,L_1)$-smooth problems. All results are derived for non-convex problems, and the bounds are given in expectation unless stated otherwise. All works assume bounded noise or bounded variance unless stated otherwise. Abbreviations: ``HT'' = heavy-tailed noise, ``Affine var.'' = affine variance.}
\label{l0l1:tab:comparison}

\setlength{\tabcolsep}{4pt}        
\renewcommand{\arraystretch}{0.9}  
\footnotesize                        

\begin{threeparttable}
\begin{tabular*}{\textwidth}{@{\extracolsep{\fill}}lccccc@{}}
\toprule[1pt]
\multirow{2}{*}{\textbf{Reference}} &
\multirow{2}{*}{\textbf{Dynamics}} &
\multicolumn{2}{c}{\textbf{Noise}} &
\multirow{2}{*}{\textbf{$(L_0,L_1)$-smooth}} &
\multirow{2}{*}{\textbf{Compression}} \\[-0.3em]
\cmidrule(lr){3-4}
& & \textbf{HT} & \textbf{Affine var.} & & \\
\midrule[1pt]
\makecell[l]{\citep{zhang2019gradient, zhang2020improved}\\
\citep{zhao2021convergence}\\
\citep{crawshaw2022robustness}\\
\citep{koloskova2023revisiting}\\
\citep{li2023convex}\tnote{\color{blue}(1)}~~~~\tnote{\color{blue}(2)}\\
\citep{hubler2024parameter}\\
\citep{li2023convergence}\tnote{\color{blue}(1)}~~~~\tnote{\color{blue}(3)}\\
\citep{gaash2025convergence}\tnote{\color{blue}(1)}~~~~\tnote{\color{blue}(3)}}
& Discrete & \xmark & \xmark & \cmark & \xmark \\
\midrule[1pt]
\makecell[l]{\citep{faw2023beyond}\tnote{\color{blue}(1)}~~~~\tnote{\color{blue}(2)}\\
\citep{wang2023convergence}\tnote{\color{blue}(1)}~~~~\tnote{\color{blue}(2)}\\
\citep{chen2023generalized}}
& Discrete & \xmark & \cmark & \cmark & \xmark \\
\midrule[1pt]
\citep{khirirat2024error} & Discrete & \xmark & \xmark & \cmark & \cmark \\
\midrule[1pt]
\citep{elbakkalielkadi2026highprobability}\tnote{\color{blue}(1)}
& Discrete & \cmark & \xmark & \cmark & \xmark \\
\midrule[1pt]\midrule[1pt]
\citep{compagnoni2025unbiased} & Continuous & \cmark & \xmark & \xmark & \cmark \\
\textbf{This chapter} & Continuous & \cmark & \cmark & \cmark & \cmark \\
\bottomrule[1pt]
\end{tabular*}

\begin{tablenotes}[flushleft]
\footnotesize
\item[{\color{blue}(1)}] High-probability convergence analysis.
\item[{\color{blue}(2)}] Convergence bounds have inverse-power dependence on the failure probability.
\item[{\color{blue}(3)}] Derived for convex problems.
\end{tablenotes}
\end{threeparttable}

\vspace{-0.2cm}
\end{table*}

\vspace{-0.4cm}
\section{Background on Relaxed Smoothness under Compression}
\label{l0l1:sec:background}

\vspace{-0.1cm}

\paragraph{$(L_0,L_1)$-smoothness and normalized methods.} The $(L_0,L_1)$-smoothness condition \citep{zhang2019gradient} relaxes global $L$-smoothness by allowing the Hessian norm to grow affinely with the gradient norm. This has motivated analyses of stochastic first-order methods under generalized smoothness assumptions, including clipping-based methods \citep{zhang2019gradient,zhang2020adaptive,koloskova2023revisiting,gorbunov2024methods}, gradient, normalized-gradient, and Polyak-type methods~\citep{vankov2024optimizing,zhao2021convergence,chen2023generalized,hubler2024parameter}, SignSGD \citep{crawshaw2022robustness}, AdaGrad \citep{faw2023beyond,wang2023convergence}, and Adam-type methods \citep{li2023convergence,zhang2024convergence}. These works show that normalization and adaptivity can be essential for stability beyond classical smoothness, especially when local curvature is controlled by the gradient scale.

\vspace{-0.1cm}

\paragraph{Compression under relaxed smoothness.} For compressed communication under relaxed smoothness, \citet{khirirat2024error} provide a representative analysis, and recent generalized-smoothness results further connect normalization, compression, and convergence guarantees \citep{lobanov2024linear,tyurin2024toward,yang2024adaptive}. However, existing results do not provide a unified treatment of distributed compression together with affine-variance growth or heavy-tailed noise under $(L_0,L_1)$-smoothness. Table~\ref{l0l1:tab:comparison} summarizes the closest related guarantees.

\vspace{-0.5cm}

\section{Preliminaries}\label{l0l1:sec:Insights}

This section fixes the objects used in the stability analysis below. 
The weak-approximation framework and the general meaning of SDE models were introduced in Chapter~\ref{chap:background}; here we only specify the distributed setup, the noise assumptions, the relaxed smoothness model, the compression operators, and the stepsize convention needed for this chapter.

\paragraph{Distributed objective and client gradient model.}
We consider the minimization of an objective written as an average over $N$ clients,
\[
    \min_{x\in\R^d} 
    \left[
    f(x) \eqdef \frac{1}{N}\sum_{j=1}^N f_j(x)
    \right],
\]
where each $f_j:\R^d\to\R$ is lower bounded, twice continuously differentiable, and represents the loss over the local data of the $j$-th client. In the stochastic setting, client $i$ has access only to mini-batch gradient estimates. If $n_i$ is the number of datapoints available to client $i$, then at a given point $x\in\R^d$ the client samples a batch 
\[
    \gamma_i \subseteq \{1,\dots,n_i\}
\]
uniformly with replacement and computes $\nabla f_{i,\gamma_i}(x)$. Under the homogeneous-client model used in this chapter, we write this estimator as a perturbation of the global gradient,
\[
    \nabla f_{i,\gamma_i}(x) = \nabla f(x) + Z_i(x),
\]
where $Z_i(x)$ denotes the stochastic gradient noise of client $i$.

\vspace{0.3cm}

\paragraph{Standing noise assumptions.}
The client noises are independent across clients: for all $x\in\R^d$ and all $i\ne j$, $Z_i(x)$ is independent of $Z_j(x)$. At each $x$, we assume that $Z_i(x)$ is absolutely continuous and has a coordinate-wise symmetric distribution. This includes substantially more general models than the Gaussian and constant-covariance assumptions often used in the SDE literature~\citep{ahn2012bayesian,chen2014stochastic,mandt2016variational,mandt2017stochastic,zhu2019anisotropic,wu2020noisy,Xie2021,li2017stochastic,mertikopoulos2018convergence,raginsky2012continuous,jastrzkebski2017three}. If $Z_i(x) \in L^1(\R^d)$, we assume $\E[Z_i(x)] = 0$; if $Z_i(x) \in L^2(\R^d)$, we denote its covariance by

\vspace{0.1cm}

\[
    \Sigma_i(x) := \Cov(Z_i(x)).
\]

\vspace{0.1cm}

Here $L^p(\R^d)$ denotes the space of random variables with finite $p$-th moment. The heavy-tailed Student-$t$ model used for DSignSGD is introduced separately when needed, since it may fall outside the finite-variance regime.

\vspace{0.1cm}

\paragraph{Landscape and noise-growth assumptions.}
The first structural assumption concerns the loss geometry. The second describes how the gradient noise may grow with the landscape.

\vspace{0.1cm}

\begin{definition}
The function $f$ is $\left(L_0,L_1\right)$-smooth, with $L_0,L_1\ge0$, if for all $x\in\R^d$,

\vspace{0.1cm}

\[
    \left\|\nabla^2 f(x)\right\|_2 
    \leq L_0+L_1\|\nabla f(x)\|_2 .
\]
\end{definition}

\vspace{0.1cm}

\begin{definition}[Extension of the assumptions from \citet{schmidt2013fast}]
The gradient noise for client $i$ has \textit{affine} $(\sigma_{0,i}^2,\sigma_{1,i}^2)$-variance if
\[
    \lVert \Sigma_i(x) \rVert_{\infty}  
    \le 
    \sigma_{0,i}^2 
    + \sigma_{1,i}^2 \lVert \nabla f(x) \rVert_2^2 .
\]
If $\sigma_{1,i}=0$, the noise has bounded variance.
\end{definition}

\newpage

\paragraph{Compression and algorithms.}
We use unbiased compressors to model lossy communication in DCSGD.

\begin{definition}
An unbiased compressor is a stochastic map $\mathcal{C}_{\xi}: \R^d \rightarrow \R^d$ such that

\vspace{0.1cm}

\[
    \E_{\xi}\left[\mathcal{C}_{\xi}(x)\right] = x
\]

\vspace{0.1cm}

and

\vspace{0.1cm}

\[
    \E_{\xi}\left[\lVert \mathcal{C}_{\xi}(x)-x\rVert_2^2\right]
    \leq 
    \omega \lVert x\rVert_2^2
\]

\vspace{0.1cm}

for a compression rate $\omega\geq0$.
\end{definition}

For a base stepsize $\eta$ and scheduler $\eta_k$, the DCSGD update is
\[
    x_{k+1} 
    =
    x_k 
    -
    \frac{\eta\eta_k}{N}
    \sum_{i=1}^{N}
    \mathcal{C}_{\xi_i}
    \bigl(
        \nabla f_{i,\gamma_i}(x_k)
    \bigr),
\]
while DSignSGD is
\[
    x_{k+1}
    =
    x_k
    -
    \frac{\eta\eta_k}{N}
    \sum_{i=1}^{N}
    \sign\bigl(
        \nabla f_{i,\gamma_i}(x_k)
    \bigr).
\]
Thus, DCSGD uses unbiased compression and must control the additional variance introduced by the compressor, whereas DSignSGD uses the sign map, which introduces bias but also normalizes the communicated direction.

\paragraph{Stepsize convention.}
To separate \emph{adaptivity} from \emph{scheduling}, we parameterize the stepsize as $\eta\eta_t$, where $\eta>0$ is a base scale and $(\eta_t)_{t\ge0}$ is a deterministic scheduler. We define
\[
    \phi_t^{(i)} \eqdef \int_0^t (\eta_s)^i\,ds
\]
and assume the standard Robbins--Monro conditions
\[
    \phi_t^{(1)} \to \infty,
    \qquad
    \frac{\phi_t^{(2)}}{\phi_t^{(1)}} \to 0
    \qquad
    \text{as } t\to\infty.
\]
A typical choice is $\eta_t=(1+t)^{-a}$ for $a\in(0,1)$, with the boundary cases $a\in\{\tfrac12,1\}$ admissible up to minor modifications.

\paragraph{Modeling terminology.}
Chapter~\ref{chap:background} already introduces the weak-approximation framework and the general SDE methodology used throughout the thesis. Here, we only fix one piece of terminology needed below: ``first-order'' and ``second-order'' refer to the order of the modified-equation construction in the learning rate $\eta$, not to the absence or presence of Hessian terms in the drift. In particular, a first-order SDE may contain Hessian-dependent drift terms.

\begin{figure}[ht!]
    \centering
    \hspace{.15cm}
    {\includegraphics[width=0.48\linewidth]{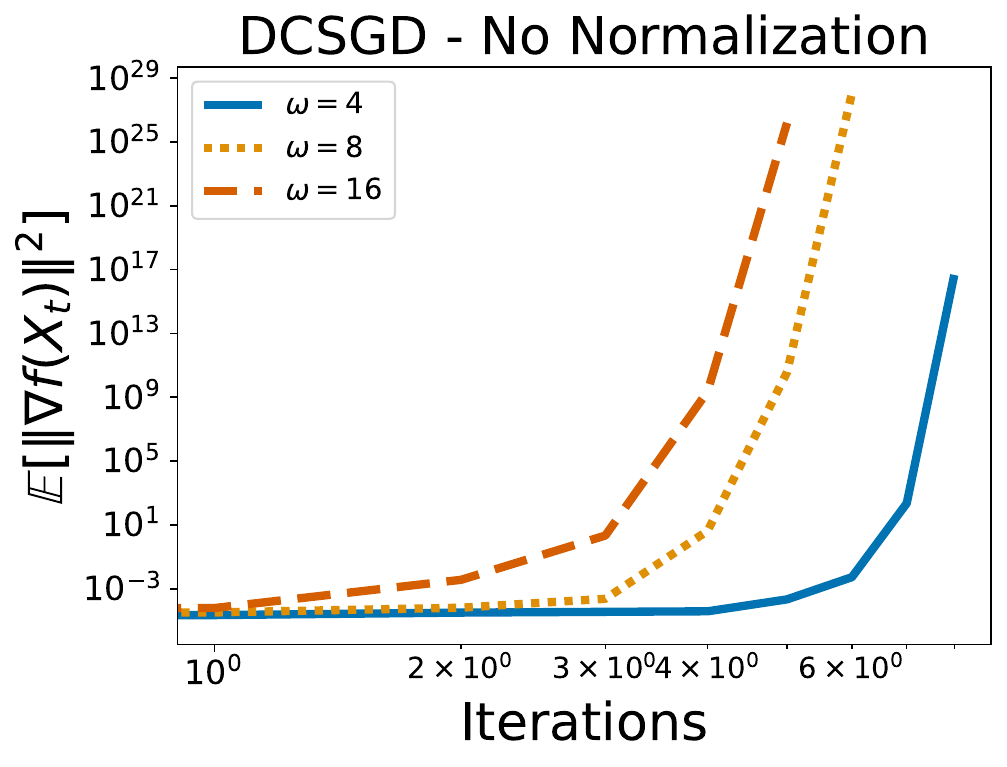}}%
    {\includegraphics[width=0.5\linewidth]{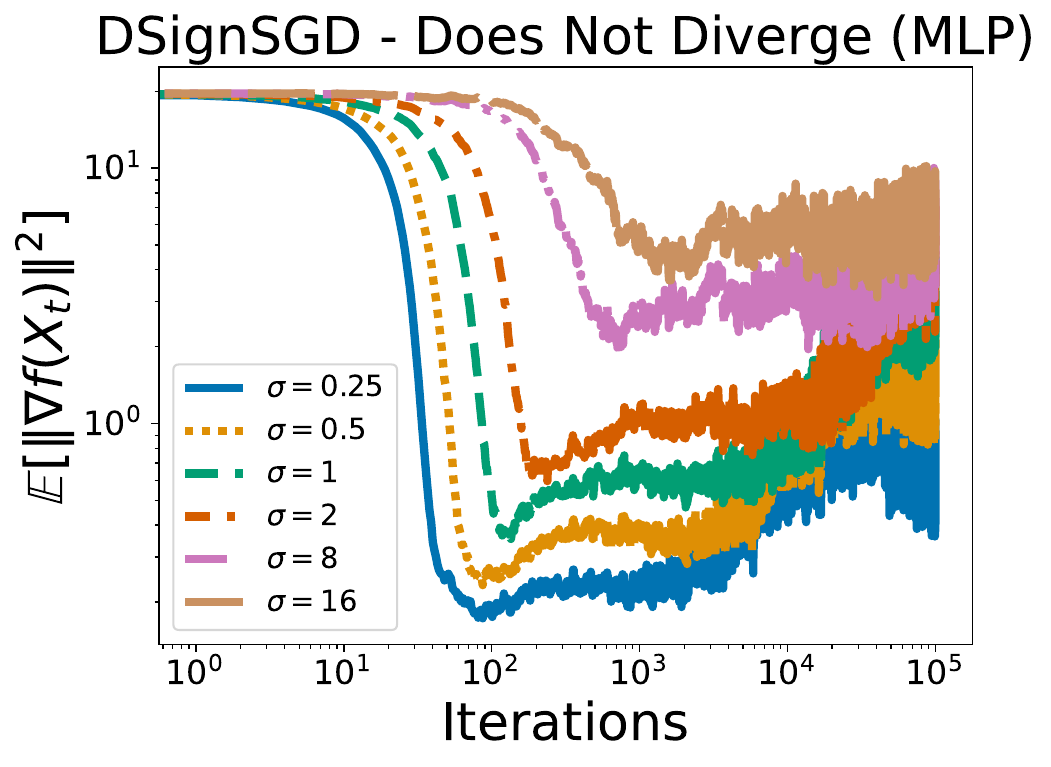}}\\
    \vspace{-0.1cm}
    {\includegraphics[width=0.5\linewidth]{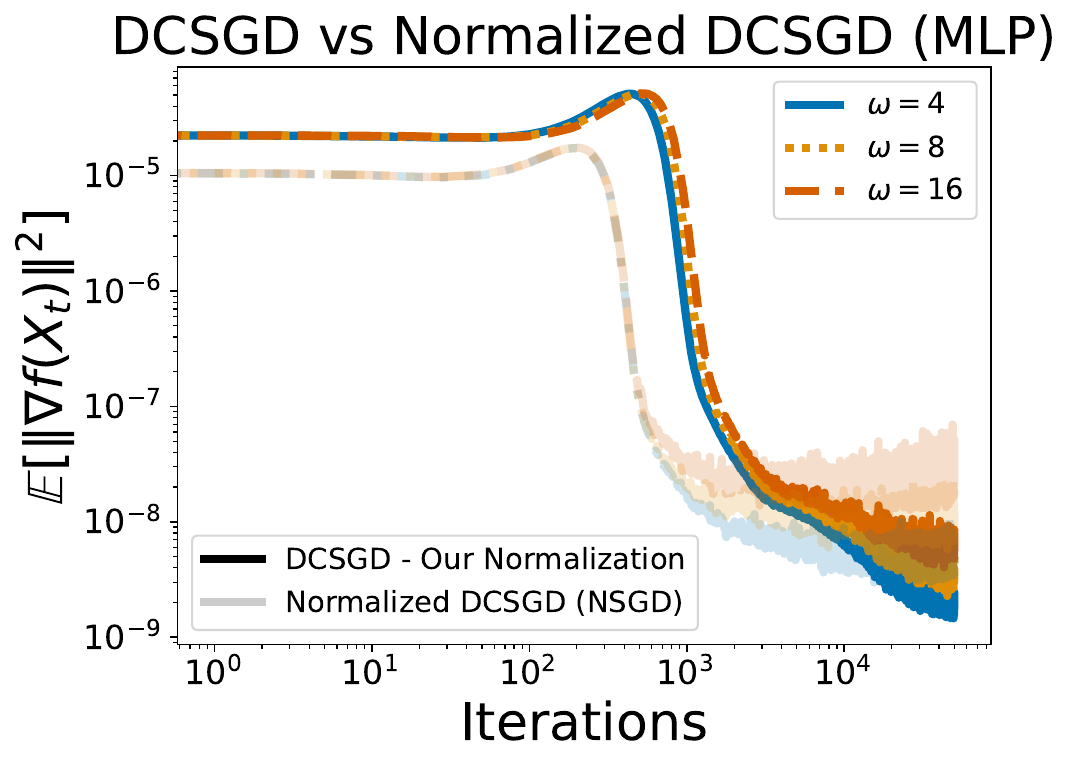}}%
    {\includegraphics[width=0.48\linewidth]{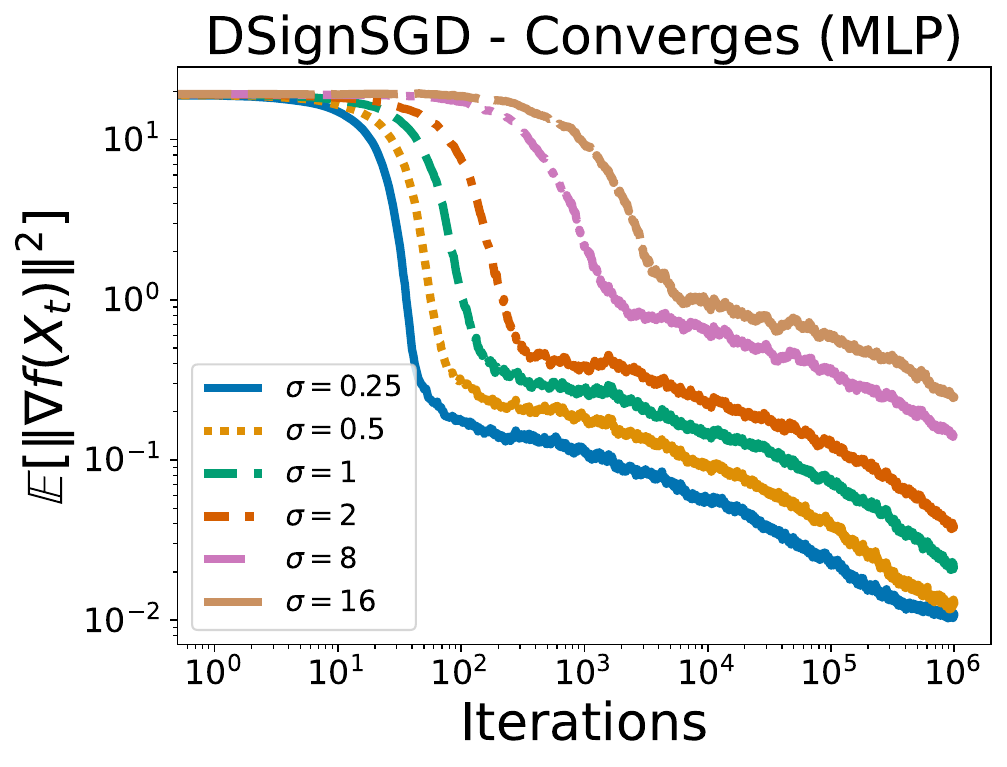}}
    \caption{\textbf{Sanity checks for our stability prescriptions on a noisy, compressed MLP training}.
\textbf{Left (DCSGD + unbiased sparsification).}
We train an MLP with $N{=}8$ clients, inject additive Gaussian gradient noise with affine variance
$Z_t\sim\mathcal{N}(0,\sigma^2\|g_t\|_2^2 I)$, and then apply unbiased random sparsification at compression levels
$\omega$ (larger $\omega$ means more aggressive sparsification).
Without any scheduler/normalization, DCSGD becomes unstable, and the divergence worsens as $\omega$ increases (Top-Left).
Using the adaptive normalization suggested by Theorem~\ref{l0l1:thm:DCSGD_2} (Eq.~\ref{l0l1:eq:StepDCSGD_UV}) stabilizes training and yields convergence for all $\omega$ (bottom-left);
We also report a baseline that applies plain Normalized SGD under the same noise and compression, which exhibits a (here, less stable) profile.
\textbf{Right (DSignSGD under heavy tails).}
We inject Student's $t$ gradient noise with $\nu{=}1$ for different scale values $\sigma$.
With a constant stepsize, DSignSGD remains stable but does not converge (Top-Right), whereas the diminishing schedule prescribed by Theorem~\ref{l0l1:thm:sign}
(here $\eta_k = 1/\sqrt{k+1}$) yields convergence across noise scales (Bottom-Right).
See Appendix~\ref{l0l1:sec:Exper} for full implementation details.}
    \label{l0l1:fig:InsightValidation_MLP}

\end{figure}

\section{Formal Statements \& Insights: Stability-Corrected SDEs}

The formal derivations and approximation statements for the SDEs used in this chapter are collected in Appendix~\ref{l0l1:sec:Asde} and Appendix~\ref{l0l1:sec:new_models}. The DCSGD models are stated in Eq.~\ref{l0l1:eq:DCSGD_SDE_App_First}--\ref{l0l1:eq:DCSGD_SDE_App_Second}, while the DSignSGD models are stated in Eq.~\ref{l0l1:eq:SDE_HSignSGD_Full_App}--\ref{l0l1:eq:SDE_HSignSGD_Full_App_SO}. We use these models to study one specific observable: the learning-rate restriction that preserves stability of the corresponding discrete optimizer: The resulting prescriptions are checked on the original algorithms in Figure~\ref{l0l1:fig:InsightValidation_MLP} and Appendix~\ref{l0l1:sec:Exper}.

\newpage

\paragraph{Overview.}
Our insights concern the conditions on the effective learning rate $\eta\eta_t$ that guarantee convergence, where $\eta_t$ is a predetermined scheduler. The goal is to determine how compression, noise structure, relaxed smoothness, and normalization influence the admissible stepsize region. We proceed in three steps. First, we show that classical first-order SDE models lead to misleading conclusions because they fail to capture basic learning-rate stability thresholds. Second, we show that classical second-order models do not fix this issue and can even predict acceleration in regimes where the discrete method diverges. Third, we use the stability-corrected SDEs to derive convergence conditions for DCSGD and DSignSGD under $(L_0,L_1)$-smoothness.

The experiments in Figure~\ref{l0l1:fig:InsightValidation_MLP} should be read as \textbf{mechanism validation} rather than competitive benchmarking: their purpose is to test whether the instability and stabilization patterns predicted by the SDE analysis appear in controlled neural-network settings. To further check that these qualitative mechanisms persist beyond the MLP setup, Appendix~\ref{sec:additional_cifar_experiments} reports additional sanity checks on ResNet-18 and ViT models trained on CIFAR-10 in a distributed setting with $N=8$ clients.


\subsection{Limits of Classic First-Order SDE Models}\label{l0l1:sec:fail1}


Consistent with the standard continuous-time approach, we start our analysis by deriving a convergence bound for DCSGD from its \textit{first}-order SDE: On the one hand, this result is very insightful and certainly captures important aspects of the dynamics. On the other hand, we quickly figure out its limitations as it fails to capture the fact that Gradient Descent on an $L$-smooth loss only converges if $\eta \eta_t < \frac{2}{L}$.

\vspace{0.3cm}

\begin{theorem}
    \label{l0l1:thm:DCSGD_1}
   {\textbf{(DCSGD, unbiased compression, affine variance)}} Let $f$ be $(L_0,L_1)$-smooth, and each client has $(\sigma_{0,i}^2, \sigma_{1,i}^2)$-variance. Define $\overline{\sigma_0^2}\eqdef \frac{1}{N} \sum_{i=1}^{N} \sigma_{0,i}^2$, $\overline{\sigma_1^2}\eqdef \frac{1}{N} \sum_{i=1}^{N} \sigma_{1,i}^2$,  $\overline{\sigma_0^2 \omega}\eqdef \frac{1}{N} \sum_{i=1}^{N} \sigma_{0,i}^2 \omega_i$, and $\overline{\sigma_1^2 \omega}\eqdef \frac{1}{N} \sum_{i=1}^{N} \sigma_{1,i}^2 \omega_i$. For $\epsilon \in (0,1)$, assume $\eta \eta_t$ is smaller than
{\small\begin{equation}\label{l0l1:eq:StepDCSGD_UV_1}
    \frac{2 \epsilon}{ \left( L_0 + L_1 \E\left[\lVert \nabla f(X_t) \rVert_2 \right] \right) \frac{\overline{\omega} + d (\overline{\sigma_1^2 \omega} + \overline{\sigma_1^2})}{N} +  \frac{  L_1 d\left(\overline{\sigma_0^2}  +  \overline{ \sigma_0^2 \omega } \right)}{N}   }.
\end{equation}}
Then, for a random time $\Hat{t}$ (independent of $X_t$) with distribution $\frac{\eta_t}{\phi_t^{(1)}}$, we have that $\E \left[\lVert \nabla f(X_{\Hat{t}}) \rVert_2^2 \right]$ is smaller than
{\small\begin{equation*}
    \frac{f(X_0)-f(X_*)}{(1-\epsilon) \phi_t^{(1)}}  + \phi_t^{(2)} \frac{  L_0(\overline{\omega} + d (\overline{\sigma_1^2 \omega} + \overline{\sigma_1^2})) +  L_1 d\left(\overline{\sigma_0^2}  +  \overline{ \sigma_0^2 \omega } \right)}{2 N (1-\epsilon) \phi_t^{(1)}} \overset{t \rightarrow \infty}{\rightarrow} 0.
\end{equation*}}
\end{theorem}

\vspace{0.15cm}

\textbf{Takeaways.} This result highlights the role of the regularity of the loss landscape and its interaction with both gradient noise and compression. Eq.~\ref{l0l1:eq:StepDCSGD_UV_1} makes explicit how stability tightens as the system becomes noisier, higher-dimensional, and more aggressively compressed. A way to read it is: \textbf{$i)$ More clients help:} increasing $N$ relaxes the constraint by countering noise and compression effects; \textbf{$ii)$ Dimension hurts:} larger $d$ tightens the condition, especially under affine variance ($\overline{\sigma_1^2}>0$); \textbf{$iii)$ Compression hurts:} $\overline{\omega}>0$ behaves as an additional distortion term and tightens the stability region;  \textbf{$iv)$ $(L_0,L_1)$ matters:} the constraint couples $L_1$ with noise and compression; when $L_1>0$, stability becomes more sensitive to the local geometry through $\E\|\nabla f(X_t)\|_2$.

\vspace{0.1cm}

At the same time, the bound reveals the core \textbf{modeling limitation}: in the noiseless, uncompressed, $L$-smooth case ($\sigma_{0,i}=\sigma_{1,i}=\omega_i=L_1=0$), the denominator in Eq.~\ref{l0l1:eq:StepDCSGD_UV_1} vanishes and the condition does not restrict $\eta\eta_t$, contradicting the basic discrete-time requirement $\eta\eta_t<2/L_0$ for GD/SGD stability \citep{ahn2022understanding}. This motivates going beyond classical first-order models.

\vspace{0.1cm}

Similarly, in Theorem~\ref{l0l1:thm:sign_1}, we leverage the first-order SDE of DSignSGD to derive the convergence bound of DSignSGD. While it recovers the results from \citep{compagnoni2025unbiased} when $L_1 =\sigma_1 = 0$, it also predicts no restrictions on the learning rate in the noiseless scenario.

Finally, we highlight that this bound is not implementable in practice, as constants such as $L_0$, $L_1$, $\sigma_{0,i}$, $\sigma_{1,i}$, and even $\E\left[\lVert \nabla f(X_t) \rVert_2 \right]$ are not known a priori. While this might look like a limitation, \textbf{this is common} in the literature \citep{gorbunov2024methods}: As with classical $\eta<2/L$-type conditions, they only identify stability regions and show how different factors driving the dynamics influence it.


\subsection{Why Classic Second-Order Models Are Not Sufficient for Stability}\label{l0l1:sec:fail2}
For didactic reasons, we now give a clear example in which classical first- and second-order models for GD do not capture the learning-rate restrictions of the discrete method. To keep the discussion transparent, we use the noiseless single-node case.


\paragraph{A quadratic sanity check.} Consider $f(x)=\tfrac{\lambda x^2}{2}$ with $\lambda>0$ in one dimension. Discrete GD with constant stepsize $\eta$ satisfies $x_{k+1} = (1-\eta\lambda) x_k$: it is stable iff $\eta<2/\lambda$.

The first-order ODE $dX_t = -\nabla f(X_t) dt = -\lambda X_t dt$ yields $f(X_t)=f(X_0)e^{-2\lambda t}$, i.e., convergence for every value of $\eta$ because the parameter $\eta$ has disappeared from the model. One might expect that moving from the first-order to the  \emph{second-order} ODE would restore the missing restriction, but in this example it does not. The classical second-order ODE from the literature,


\begin{equation}
    dX_t = -\nabla f(X_t) dt - \frac{\eta}{2}\nabla^2 f(X_t)\nabla f(X_t) dt,
\end{equation}


implies $f(X_t)=f(X_0)e^{-2\lambda(1+\lambda\eta/2)t}$: it again predicts convergence for all $\eta$ and even suggests faster decay as $\eta$ grows, whereas the discrete GD iteration diverges once the learning rate is large enough.

\paragraph{A quartic sanity check: no universal stepsize under $(L_0,L_1)$-smoothness.} The quadratic example above highlights that classical ODE/SDE models can miss the \emph{global} $L$-smooth stepsize restriction. Under $(L_0,L_1)$-smoothness, an even sharper pathology occurs: there may be \emph{no single constant stepsize} that guarantees stability \emph{uniformly over initializations}. A minimal example is the one-dimensional quartic \( f(x)=\tfrac{x^4}{4}, \) which is not $L$-smooth. In this case, a GD step with constant stepsize $\eta$ reads
\[
x_{k+1}=x_k-\eta \nabla f(x_k)=x_k-\eta x_k^3 = x_k(1-\eta x_k^2).
\]
Hence, one needs $\eta< 2/x_k^2$ to prevent instantaneous expansion, meaning that stability depends on the \emph{current scale} of the iterate. In particular, there is \emph{no universal constant} $\eta>0$ that stabilizes GD for all initializations: for any $\eta$, choosing $|x_0|>\sqrt{2/\eta}$ makes GD expand at the first step.

\vspace{0.1cm}

The first-order ODE is \( dX_t=-X_t^3\,dt, \) which yields an explicit globally convergent trajectory \( X_t=(X_0^{-2}+2t)^{-1/2} \) and thus predicts convergence \emph{independently} of $\eta$. The classical second-order ODE, \( dX_t=-X_t^3\,dt-\tfrac{3\eta}{2}X_t^5\,dt, \) makes the loss decrease even \emph{faster} as $\eta$ grows (the additional term is purely damping), again contradicting the discrete-time instability for large initialization.

\vspace{0.15cm}

\textbf{Takeaway.} The limitation of these classical ODE models is twofold for the stability question: (i) they do not recover the learning-rate restriction needed for discrete stability; (ii) in these examples, they do not reproduce the divergence observed at large learning rates. While the first is non-controversial, the second might feel a bit stretched, as ODEs are more reliable when the learning rate is small, and one could argue we pushed the use of ODEs outside of their ``validity region''. However, our analysis of the quartic function shows that even for an infinitesimally small learning rate, both the ODEs of GD predict convergence independently of the learning rate, while GD actually has a restriction on the learning rate depending on the initialization. Therefore, neither first- nor second-order ODEs of GD correctly model the dynamics of GD on $(L_0,L_1)$-smooth functions even at infinitesimally small learning rates: More details in Section~\ref{l0l1:sec:quartic}.

\vspace{0.15cm}

\paragraph{Comparison With Discrete-Time Analysis.} Here, we take a step back and closely compare the dynamics of the loss function in discrete-time with that in continuous time as prescribed by the ODEs of GD. Using a second-order Taylor expansion around $x_k$ along the GD step gives

\begin{align}\label{l0l1:eq:loss_discr}
    \frac{f(x_{k+1}) - f(x_k)}{\eta}
    & = - \|\nabla f(x_k)\|^2   + \textcolor{purple}{\tfrac{\eta}{2}\nabla f(x_k)^\top \nabla^2 f(x_k)\, \nabla f(x_k)} + O_{x_k}(\eta^2).
\end{align}
Here, $O_{x_k}(\eta^2)$ denotes a term bounded by $C(x_k)\eta^2$ for small enough $\eta$, with $C(x_k)$ independent of $\eta$. However, the first-order ODE of GD implies that

\begin{equation}
    d f(X_t) = - \lVert \nabla f(X_t) \rVert_2^2 dt.
\end{equation}

We observe that this continuous-time loss drift is completely missing the $\bigO(\eta)$ correction highlighted in \textcolor{purple}{purple color} in Eq.~\ref{l0l1:eq:loss_discr}. The natural step is to use the 2nd-order ODE, which implies that


\begin{align}
    d f(X_t) & = - \lVert \nabla f(X_t) \rVert_2^2 dt  \textcolor{emphgreen}{\scalebox{1.1}{$\boldsymbol{-}$}}      \textcolor{purple}{\tfrac{\eta}{2} \nabla f(X_t)^{\top}\nabla^2 f(X_t) \nabla f(X_t) dt}.
\end{align}


While this ODE of the loss \textit{does} incorporate some second-order information highlighted in \textcolor{purple}{purple color}, We observe that its \textcolor{emphgreen}{sign} is flipped with respect to the discrete-time loss drift in Eq.~\ref{l0l1:eq:loss_discr}. This flipped sign is exactly the factor responsible for the mismatch of this second-order ODE for the stability mechanism studied here.

\begin{table}[t]
\centering
\caption{Comparison of the learning rate constraints on $\eta \eta_t$ derived from classic SDEs vs.\ our SDEs.
Each row corresponds to the theorem pairs: DCSGD (Theorem~\ref{l0l1:thm:DCSGD_1} vs.~Theorem~\ref{l0l1:thm:DCSGD_2}) and DSignSGD (Theorem~\ref{l0l1:thm:sign_1} vs.~Theorem~\ref{l0l1:thm:sign}).
Below, $G \eqdef \left( L_0 + L_1 \E\left[\lVert \nabla f(X_t) \rVert_2 \right] \right)$.}
\label{l0l1:tab:compare_1st_2nd}

\setlength{\tabcolsep}{6pt}
\renewcommand{\arraystretch}{1.25}
\footnotesize

\begin{threeparttable}
\resizebox{\columnwidth}{!}{%
\begin{tabular}{@{}c c c@{}}
\toprule[1pt]
\textbf{Setting} & \textbf{Classic SDE} & \textbf{Our SDE} \\
\midrule[1pt]

\textbf{DCSGD}
&
$\displaystyle
\frac{2 \epsilon}{
G \tfrac{\overline{\omega} + d (\overline{\sigma_1^2 \omega} + \overline{\sigma_1^2})}{N}
+ \tfrac{L_1 d\left(\overline{\sigma_0^2} + \overline{\sigma_0^2 \omega}\right)}{N}
}
$
&
$\displaystyle
\frac{2 \epsilon}{
G\left(
\textcolor{orange}{\mathbf{1}}
+ \tfrac{\overline{\omega} + d (\overline{\sigma_1^2 \omega} + \overline{\sigma_1^2})}{N}
\right)
+ \tfrac{L_1 d\left(\overline{\sigma_0^2} + \overline{\sigma_0^2 \omega}\right)}{N}
}
$
\\

\midrule[1pt]

\textbf{DSignSGD}
&
$\displaystyle
\frac{\ell_{\nu}}{K}
\quad \text{s.t.} \quad
K = \frac{L_1 d \sigma_{\mathcal{H},1}}{2N}
$
&
$\displaystyle
\frac{\ell_{\nu}}{K}
\quad \text{s.t.} \quad
K = \frac{L_1 d \sigma_{\mathcal{H},1}}{2N}
+ \textcolor{orange}{\sqrt{d}\left(L_0+L_1\right)M_{\nu}}
$
\\

\bottomrule[1pt]
\end{tabular}%
}
\end{threeparttable}
\end{table}

\textbf{Deriving a New Model: An Ansatz Approach.} Therefore, we understand that choosing the right model for the iterates is critical to capture the aspects of the dynamics under analysis. Inspired by a classic approach in physics, we propose an \textit{ansatz} for an ODE of the iterates of GD and seek one that models the loss dynamics more closely, which is exactly the information needed to recover the correct stepsize stability threshold. For $\alpha \in \mathbb{R}$, we propose:

\vspace{-0.55cm}

\begin{equation}\label{l0l1:eq:ansatz}
    dX_t = - \nabla f(X_t) dt + \alpha\eta\nabla^2 f(X_t) \nabla f(X_t) dt,
\end{equation}
which implies that the loss dynamics is driven by
\begin{align}
    d f(X_t) & = - \lVert  \nabla f(X_t) \rVert_2^2 dt  + \alpha\eta \nabla f(X_t)^{\top}\nabla^2 f(X_t) \nabla f(X_t) dt.
\end{align}
Matching the induced loss drift with the discrete-time generator expansion in Eq.~\ref{l0l1:eq:loss_discr} (i.e., comparing $\frac{d}{dt}f(X_t)$ with $\frac{f(x_{k+1})-f(x_k)}{\eta}$ up to $\bigO(\eta)$) suggests choosing $\alpha = \frac{1}{2}$, which is the unique choice within the ansatz family that recovers the exact quadratic stability threshold. Therefore, we obtain that

\vspace{-0.55cm}

\begin{equation}\label{l0l1:eq:our_ode}
    dX_t = - \nabla f(X_t) dt  \textcolor{orange}{\scalebox{1.1}{$\boldsymbol{+}$}}       \frac{\eta}{2}\nabla^2 f(X_t) \nabla f(X_t) dt,
\end{equation}
is our candidate ODE for GD: We formalize this in Section~\ref{l0l1:sec:new_models}, and Theorem~\ref{l0l1:thm:gd_sde} extends this formalization to the stochastic setting. Importantly, in the \textbf{quadratic case} studied above, it implies that

\vspace{-0.515cm}

\begin{equation}
    f(X_t) = f(X_0) e^{-2\lambda\left(1-\tfrac{\lambda \eta}{2}\right)t},
\end{equation}
which, consistently with GD, converges only if $\eta < \frac{2}{\lambda}$. In the \textbf{quartic case}, this ODE implies that
\[
df(X_t) = \Bigl(-X_t^6 + \tfrac{3\eta}{2}X_t^8\Bigr)\,dt,
\]
which matches the discrete-time loss expansion
\[
\frac{f(x_{k+1})-f(x_k)}{\eta} = -x_k^6 + \tfrac{3}{2}\eta x_k^8 + O(\eta^2).
\]

Crucially, this model predicts that for sufficiently large $|X_t|$, the drift becomes \emph{repulsive} and the loss can increase, mirroring the fact that on $(L_0,L_1)$-smooth landscapes admissible stepsizes must shrink with the local gradient scale, rather than being globally constant or deterministic.

\vspace{-0.2cm}

\paragraph{Conclusion:} This analysis suggests that a higher order of a continuous-time model does not necessarily translate into better modeling of every discrete-time property. In particular, we find that appropriately corrected \textbf{first}-order SDEs are more faithful than the classical first- \textbf{and} second-order models for the particular stability thresholds considered here.

\vspace{-0.1cm}

\subsection{Results Derived via Our SDEs} \label{l0l1:sec:SecondOrder}

\vspace{-0.1cm}

In this subsection, we report the convergence bounds for newly derived models of DCSGD and DSignSGD.  Compared to standard first- and second-order models, our models reveal the interaction between learning rate schedules, loss landscape, batch noise, and compression in a way that is consistent with the discrete dynamics of known cases in the literature. Before presenting these results, Table~\ref{l0l1:tab:compare_1st_2nd} summarizes how the constraint on $\eta\eta_t$ changes when moving from leveraging the classic SDEs to ours. The \textcolor{orange}{orange color} indicates terms that \emph{only} appear due to the use of our SDEs.

\begin{theorem}
    \label{l0l1:thm:DCSGD_2}
   {\textbf{(DCSGD, unbiased compression, affine variance)}} Let $f$ be $(L_0,L_1)$-smooth, and each client have $(\sigma_{0,i}^2, \sigma_{1,i}^2)$-variance. Define $\overline{\sigma_0^2}\eqdef \frac{1}{N} \sum_{i=1}^{N} \sigma_{0,i}^2$, $\overline{\sigma_1^2}\eqdef \frac{1}{N} \sum_{i=1}^{N} \sigma_{1,i}^2$,  $\overline{\sigma_0^2 \omega}\eqdef \frac{1}{N} \sum_{i=1}^{N} \sigma_{0,i}^2 \omega_i$, and $\overline{\sigma_1^2 \omega}\eqdef \frac{1}{N} \sum_{i=1}^{N} \sigma_{1,i}^2 \omega_i$. For $\epsilon \in (0,1)$, assume $\eta \eta_t$ is smaller than
{\small\begin{equation}\label{l0l1:eq:StepDCSGD_UV}
    \frac{2 \epsilon}{ \left( L_0 + L_1 \E\left[\lVert \nabla f(X_t) \rVert_2 \right] \right)\left( \textcolor{orange}{\mathbf{1}} + \frac{\overline{\omega} + d (\overline{\sigma_1^2 \omega} + \overline{\sigma_1^2})}{N} \right) +  \frac{  L_1 d\left(\overline{\sigma_0^2}  +  \overline{ \sigma_0^2 \omega } \right)}{N}   }.
\end{equation}}
Then, for a random time $\Hat{t}$ (independent of $X_t$) with distribution $\frac{\eta_t}{\phi_t^{(1)}}$, we have that $\E \left[\lVert \nabla f(X_{\Hat{t}}) \rVert_2^2 \right]$ is smaller than
{\small\begin{equation}
   \frac{1}{(1-\epsilon) \phi_t^{(1)}} \left( f(X_0)-f(X_*)  + \phi_t^{(2)} \frac{\eta (L_0+L_1)d(\overline{\sigma_0^2} + \overline{\sigma_0^2 \omega})}{2 N}\right) \overset{t \rightarrow \infty}{\rightarrow} 0.
\end{equation}}
\end{theorem}

\vspace{-0.1cm}

\textbf{Takeaways.} The key qualitative difference from Theorem~\ref{l0l1:thm:DCSGD_1} is the \emph{baseline term} $1$ inside the stability constraint (Eq.~\ref{l0l1:eq:StepDCSGD_UV}), which restores the correct noiseless $L$-smooth restriction: setting $\sigma_{0,i}=\sigma_{1,i}=\omega_i=L_1=0$ yields $\eta\eta_t < 2/L_0$. More broadly:\textbf{ $i)$} The constraint quantifies how \textbf{compression} and \textbf{affine variance} amplify the effective ``adaptivity pressure'': the more aggressive the compression (larger $\overline{\omega}$) and/or the stronger the variance growth ($\overline{\sigma_1^2}$), the more the stepsize must be normalized. \textbf{$ii)$} Under $(L_0,L_1)$-smoothness, stability is inherently \textbf{geometry dependent} (through $\E\|\nabla f(X_t)\|_2$), reflecting that there may be no universal constant stepsize guaranteeing stability uniformly over the trajectory. \textbf{$iii)$} Although Eq.~\ref{l0l1:eq:StepDCSGD_UV} is a sufficient condition rather than a closed-form tuning rule, it plays the same conceptual role as the classical $\eta<2/L$ condition: it delineates a stability region and reveals how the right amount of normalization necessary to ensure convergence is dictated jointly by the compression rate, the variance structure of the noise, and the geometry of the landscape. In this sense, this result offers practitioners concrete guidance on when and how to stabilize DCSGD in challenging regimes. \textbf{$iv)$} The insights derived are in accordance with some known in the literature: $1.$ In the noiseless setup $\overline{\sigma_0} = \overline{\sigma_1} = 0$, normalizing the update step naturally emerges as a condition for convergence, in accordance with \citep{gorbunov2024methods}; $2.$ When $L_1 \overline{\sigma_1^2} > 0$, stronger adaptivity is required, in line with insights derived from analyses of Adagrad \citep{wang2023convergence} and NSGD \citep{chen2023generalized}. \textbf{$v)$} \textbf{Novelty.} To the best of our knowledge, Eq.~\ref{l0l1:eq:StepDCSGD_UV} is the first stability region that simultaneously captures $(L_0,L_1)$-geometry, \emph{unbiased} gradient compression, and \emph{affine-variance} noise growth for DCSGD; Additionally, existing $(L_0,L_1)$ results typically treat either affine-variance without compression or compression under more restrictive noise assumptions (cf. Table~\ref{l0l1:tab:comparison}).

{\textbf{DSignSGD, structured noise without a bounded first moment.}}
To provide informative results for the convergence of DSignSGD under heavy-tailed batch noise, we additionally assume structured noise following a Student-$t$ distribution: {\small$\nabla f_{\gamma_i}(x) = \nabla f(x) +  \sqrt{\Sigma_i} Z_i$} s.t. {\small$Z_i \sim t_{\nu}(0, I_d)$}, $\nu$ are the degrees of freedom, and \textit{scale matrices}\footnote{These are \textit{not} covariance matrices, but we use the same notation to facilitate comparability.} {\small$\Sigma_i= \diag(\sigma_{1,i}^2, \cdots, \sigma_{d,i}^2)$}. Note that if $\nu=1$, the \textit{expected value} of $Z_i$ is \textit{unbounded}, thus modeling much more pathological noise than simple affine $(\sigma_0^2,\sigma_1^2)$-variance.

\begin{theorem}\label{l0l1:thm:sign} Let $f$ be $(L_0,L_1)$-smooth, $\Sigma_i \leq \sigma_{\text{max}, i}^2$, $\sigma_{\mathcal{H},1}$ be the harmonic mean of $\{\sigma_{\text{max}, i} \}$, and {\small$K \eqdef  \left(\frac{L_1 d \sigma_{\mathcal{H},1}}{2 N} + \textcolor{orange}{\sqrt{d}(L_0+L_1) M_{\nu}}\right)$}. Then, for $\eta \eta_t <\frac{\ell_{\nu}}{K} $ and random time $\Tilde{t}$ (independent of $X_t$) with distribution $\frac{\eta_t \ell_{\nu} - \eta_t^2 \eta K}{\phi_t^{(1)} \ell_{\nu}  - \phi_t^{(2)} \eta K}$, we have that $\E \left[ \lVert \nabla f\left(X_{\Tilde{t}}\right)\rVert_2^2 \right]$ is smaller than
 {\small\begin{equation}
     \frac{\sigma_{\mathcal{H},1}}{\phi_t^{(1)} \ell_{\nu}  - \phi_t^{(2)} \eta K} \left[ f(X_0)-f(X_*) + \phi_t^{(2)} \eta (L_0+L_1) \left[ \frac{d}{2 N} + \frac{M_{\nu}\sqrt{d}}{\sigma_{\mathcal{H},1} } \right] \right]
\end{equation}}
and converges to $0$ as $t \rightarrow \infty$.

\end{theorem}

\vspace{-0.1cm}

\textbf{Takeaways.} Heavier tails (smaller $\nu$) and larger noise scales (larger $\sigma_{\max,i}$) tighten the admissible stepsize through $K$. The crucial difference from the first-order SDE analysis (Theorem~\ref{l0l1:thm:sign_1}) is the appearance of an additional baseline term: Even when $\sigma_{\max,i}=0$, the bound still enforces a nontrivial restriction $\eta\eta_t \lesssim 1/\sqrt{d}(L_0+L_1)$. Finally, unlike DCSGD (see Eq.~\ref{l0l1:eq:StepDCSGD_UV}), DSignSGD does \emph{not} require the stepsize to scale inversely with $\|\nabla f\|$: The sign update already induces an implicit normalization, which is consistent with the stability behavior in Figure~\ref{l0l1:fig:InsightValidation_MLP}.

\vspace{-0.2cm}

\section{Conclusion}

This chapter closed Part~\ref{part:compression} and the technical development of the thesis by returning to the distributed compressed setting of Chapter~\ref{chap:compression} under more realistic smoothness and noise assumptions. Chapter~\ref{chap:compression} showed that compression changes stochastic dynamics by altering the drift--diffusion balance. Here, we asked a sharper question: when the loss is only $(L_0,L_1)$-smooth and the noise may have affine variance or heavy tails, which continuous-time model remains faithful to the learning-rate restrictions that keep the discrete optimizer stable?

\paragraph{Conceptual contribution: stability-corrected continuous-time models.}
The conceptual contribution of the chapter is the development of continuous-time models for distributed stochastic optimizers under $(L_0,L_1)$-smoothness that are explicitly \emph{stability-corrected}. A key finding is that, in this regime, standard SDEs used in the literature can be qualitatively misleading for stability: both the first- and second-order SDEs may miss the discrete-time stepsize restrictions, and the classical second-order model can predict benign or faster behavior in examples where the underlying algorithm is unstable. The chapter therefore prioritizes \emph{stability fidelity}: the drift is modified so that the continuous-time dynamics retain the curvature-dependent terms in the discrete loss expansion that determine the correct stability threshold.

\paragraph{Technical contribution: SDE models and convergence guarantees beyond classical assumptions.}
Technically, the resulting stability-corrected SDEs provide, to the best of our knowledge, the one of the first SDE-based treatments of stochastic optimization under $(L_0,L_1)$-smoothness. Using these models, we derived convergence bounds for distributed methods with \emph{unbiased compression} and noise models that go beyond bounded variance, including \emph{affine-variance growth} and \emph{heavy-tailed} regimes. The resulting stepsize and stability prescriptions make explicit how geometry, compression strength, dimension, and noise structure shrink the stable region. This clarifies precisely which mechanisms classical models can miss under $(L_0,L_1)$-smoothness, and why the interaction between relaxed smoothness, compression, and nonstandard noise requires a stability-aware continuous-time model.

\paragraph{Practical implications.}
The practical message is that, for DCSGD, \emph{noise- and compression-dependent normalization} emerges as the natural mechanism for remaining stable. The required normalization level is not arbitrary: it is jointly determined by the compression rate, the noise-growth parameters, and the $(L_0,L_1)$ geometry. In contrast, DSignSGD's elementwise normalization provides stability against the heavy-tailed noise models considered here, enabling convergence under standard diminishing stepsize schedules even in regimes where the raw noise can have unbounded expectation. The experiments on DNNs corroborate these qualitative predictions.

More broadly, the chapter refines the methodology of the thesis. SDEs are useful diagnostic tools, but only if the model is faithful to the phenomenon being studied. For loss floors, stationary behavior, privacy--utility trade-offs, or scaling laws, the classical modeling viewpoint of Chapter~\ref{chap:background} is often the right lens. For stability under relaxed smoothness, however, the model must preserve the discrete stability mechanism. Otherwise, prescriptions derived from the continuous-time surrogate may push the actual optimizer outside its stable regime.

This observation affects several common uses of SDEs in optimization. SDEs are already used to study convergence bounds, learning-rate schedules, batch-size control, and scaling laws~\citep{orvieto2019continuous,zhao2022batch,jastrzkebski2017three,compagnoni2024sde,compagnoni2025unbiased,compagnoni2025adaptive}. If the continuous-time surrogate predicts convergence while missing the discrete-time stability region, then prescriptions derived from it can be misleading. For instance, batch-size schemes based on classical SDE control problems~\citep{zhao2022batch} should incorporate constraints preventing ratios such as $\eta/B(t)$ from leaving the stable regime; learning-rate schedules derived from continuous-time convergence bounds on suboptimality or gradient norm~\citep{orvieto2019continuous,compagnoni2024sde,compagnoni2025unbiased,compagnoni2025adaptive} should be interpreted together with admissible stepsize regions; and SDE-based scaling laws, such as the $\eta/B$ linear scaling rule~\citep{jastrzkebski2017three} and square-root scaling rules for adaptive methods~\citep{compagnoni2025adaptive}, should be viewed as valid only within the stability limits imposed by the corrected dynamics, for instance in terms of admissible batch-size and stepsize ranges.

Finally, the contribution is intentionally foundational rather than algorithmic. The goal is not to propose a new optimizer, but to provide a unified, stability-corrected SDE framework for understanding how noise, compression, and normalization interact under relaxed smoothness assumptions. This framework suggests several natural extensions, including heterogeneous clients and client-drift corrections~\citep{stich2020communication,karimireddy2020scaffold}, error-feedback and error-control mechanisms for biased or contractive compressors~\citep{karimireddy2019errorfeedback,stich2018sparsified,gao2023econtrol}, and analogous analyses for modern methods with implicit second-order structure, such as momentum/NAG and adaptive optimizers including AdamW and RMSprop. With this, Part~\ref{part:compression} completes the arc from compression as a noise-shaping mechanism to stability as a modeling requirement. Chapter~\ref{chap:conclusion} now returns to the six research questions and distills the common lessons across all three parts of the thesis.


\chapter{Conclusion}
\label{chap:conclusion}

This thesis pursued one viewpoint in six substantively different corners of stochastic optimization: modern optimizers are noise-shaping mechanisms, and SDEs provide a useful language for making this interaction explicit. In each case the recipe was the same: derive a continuous-time model of the discrete optimizer, typically as a weak approximation; read off its drift and diffusion; extract the implicit regularizers, stability conditions, and scaling laws that follow; and validate the resulting predictions on the discrete algorithm. Across the thesis, this recipe turned qualitative algorithmic intuitions into checkable mathematical predictions, often in the form of explicit hyperparameter scaling laws. The conclusions should be read under the assumptions stated in each chapter: the SDEs are diagnostic models for specified observables and regimes, not universal replacements for discrete-time analysis. Overall, we hope to have convinced the reader that the continuous-time SDE framework is neither a rhetorical device nor a trick restricted to isolated settings, but a genuine methodology whose predictions are concrete enough to guide the interpretation, and in several cases the tuning, of large-scale neural-network training.
\section{Revisiting the research questions}
\label{sec:conclusion-rqs}

Chapter~\ref{chap:introduction} framed the thesis around six research questions. We answer them below, summarizing the main insight that each chapter contributes.

\begin{takeawaybox}[title={Research question 1}]
\textbf{Which aspects of SAM's geometric bias and failure modes can we reveal?}
Chapter~\ref{chap:sam} derived SDEs for SAM and two of its variants, USAM and DNSAM, and showed that their drift carries an implicit gradient-norm penalty --- $\rho\|\nabla f\|^2$ for USAM and $\rho\|\nabla f\|$ for SAM --- while the diffusion is amplified by the Hessian in the mini-batch regime. Reading the two objects together explains why, under the assumptions of the chapter, SAM is biased toward flatter regions and why sharp minima can be destabilized by Hessian-amplified noise. The same SDE exposes a less advertised failure mode: near some saddles, the SAM drift can become attractive or can delay escape relative to SGD. Thus the same geometric perturbation that biases SAM toward flat regions can also create unfavorable behavior in saddle-like regions.
\end{takeawaybox}

\begin{takeawaybox}[title={Research question 2}]
\textbf{How do extra-gradient and Hamiltonian-gradient corrections change stochastic minimax dynamics?}
Chapter~\ref{chap:minimax} extended the drift-diffusion viewpoint from scalar loss minimization to stochastic vector fields. The SDEs for SGDA, SEG, and SHGD showed that SEG adds an implicit vector-field regularization term, whereas SHGD injects explicit curvature through the Hamiltonian. In bilinear and generalized games, It\^o calculus yielded closed-form dynamics and convergence conditions, which in turn revealed a speed-performance trade-off between the methods. The chapter, therefore, showed that the SDE framework is not restricted to potential landscapes: it can also compare methods whose dynamics are rotational and non-potential.
\end{takeawaybox}

\vspace{0.1cm}

\begin{takeawaybox}[title={Research question 3}]
\textbf{How do adaptive optimizers behave under large, heavy-tailed, or weight-decay-coupled noise?}
Chapter~\ref{chap:adaptive} derived SDEs for SignSGD, RMSprop(W), and Adam(W). The main message is that adaptivity changes the way noise impacts the dynamics. For SignSGD, the convergence speed deteriorates with the noise scale, but the asymptotic loss depends linearly on the standard deviation of the noise, in contrast with the quadratic dependence for SGD. This gives the method a stability advantage in regimes where variance-based analyses are too fragile, including certain heavy-tailed settings covered by the assumptions. For RMSpropW and AdamW, the SDEs showed how adaptivity, curvature, and decoupled weight decay interact in high-noise local regimes, and led to scaling laws for the hyperparameters of AdamW. These laws were validated on several architectures, including a 160M-parameter language model.
\end{takeawaybox}

\vspace{0.4cm}

\begin{takeawaybox}[title={Research question 4}]
\textbf{How does privacy noise alter utility, tuning, and optimizer choice in differentially private training?}
Chapter~\ref{chap:dp} studied the same adaptive mechanism under externally imposed privacy noise. The chapter derived SDEs for DP-SGD and DP-SignSGD and separated two protocols. With fixed hyperparameters, DP-SGD converges at a speed independent of the privacy budget $\varepsilon$ but pays a $\bigo(1/\varepsilon^2)$ privacy-utility cost, whereas DP-SignSGD pays $\bigo(1/\varepsilon)$, which is more favorable in the high-privacy regimes considered under fixed hyperparameters. With best-tuned hyperparameters, the two methods have comparable asymptotic order, but the optimal learning rate of DP-SGD scales linearly with $\varepsilon$, while that of DP-SignSGD --- and empirically of DP-Adam --- is approximately $\varepsilon$-independent. This makes adaptive methods attractive from a tuning perspective, because their learning rates are less sensitive to the privacy budget in the regimes studied.
\end{takeawaybox}

\vspace{0.4cm}

\begin{takeawaybox}[title={Research question 5}]
\textbf{How does compression change the stochastic dynamics of distributed learning?}
Chapter~\ref{chap:compression} derived SDEs for DSGD, DCSGD, and DSignSGD that separate mini-batch noise from client averaging and compression noise. Unbiased compression preserves the expected update but can amplify its variance, slow convergence, and make DCSGD fragile in regimes where the gradient variance is large or unbounded. On the contrary, sign-based compression is biased and its normalization changes the distributed noise geometry and can allow DSignSGD to remain stable in those regimes under the theorem assumptions.  Scaling laws linking $\eta$, $B$, the compression rate $\omega$, and the number of clients $N$ follow from the SDEs.
\end{takeawaybox}

\vspace{0.4cm}

\begin{takeawaybox}[title={Research question 6}]
\textbf{How should SDE models be modified to remain predictive under $(L_0,L_1)$-smoothness?}
Chapter~\ref{chap:l0l1} showed that the classical first- and second-order SDEs of the literature can be qualitatively wrong for stability prediction in this regime: they may predict benign or even accelerated convergence, in examples where the discrete algorithm is unstable. We introduced \emph{stability-corrected} SDEs whose drift carries an explicit curvature correction. They yield a precise characterization of the degree of normalization that DCSGD needs to remain stable, as a joint function of $\omega$, the noise-growth coefficient $\sigma_1$, and the $(L_0,L_1)$-smoothness parameters; DSignSGD, by contrast, inherits the required normalization from its sign-compressed update.
\end{takeawaybox}

\vspace{0.4cm}

Taken together, these answers trace the progression of the thesis: first, geometry reveals how curvature, sharpness, and rotations shape stochastic dynamics; next, adaptivity shows how optimizers transform endogenous and exogenous noise; the final two questions move the same viewpoint to distributed communication and to the stability limits of the SDE methodology. The next section extracts the common methodological lessons from this progression.

\section{Cross-cutting themes}
\label{sec:conclusion-themes}

Answering the six questions one by one does not yet convey the methodological claim of the thesis. That claim becomes visible only when the six studies are placed side by side, at which point several observations crystallize.

\paragraph{The drift and the diffusion are two windows onto the same object.} After augmenting the state when necessary, the optimizers in this thesis are modeled by SDEs of the form
\[
  \diff X_t = b(X_t)\,\diff t + \sqrt{\eta}\,\sigma(X_t)\,\diff W_t.
\]

Through It\^o calculus, this representation turns drift and diffusion into equations for concrete observables: expected loss, squared distance to a reference point, gradient norms, and local stationarity covariances.  The drift reveals the deterministic force that the algorithm follows after its stochastic update has been averaged: regularization in SAM, vector-field correction in minimax methods, adaptive preconditioning in Adam-type methods, privacy-dependent effective motion in private training, and stability corrections under $(L_0,L_1)$-smoothness.  The diffusion coefficient, through $\sigma\sigma^\top$, reveals how the algorithm shapes randomness: Hessian-amplified mini-batch noise, privacy noise, compression noise, heavy-tailed fluctuations, or normalization-induced changes in the noise geometry.  The central message of the thesis is that many scaling laws and qualitative phenomena become visible only when these two coefficients are read together.

\paragraph{Noise becomes an algorithmic ingredient.} A recurring lesson of the thesis is that noise is not merely an external disturbance added to an otherwise deterministic optimization procedure.  Modern optimizers often make noise part of the algorithm itself: they perturb parameters before measuring gradients, normalize stochastic signals, inject privacy noise, or compress communicated updates.  This thesis treats noise as a structured object whose effect depends on where it enters the algorithm and how the algorithm transforms it. This principle appears in different forms across the thesis.  In SAM, the sharpness-aware perturbation turns mini-batch noise into a curvature-dependent diffusion and simultaneously changes the drift through gradient-norm regularization. In minimax optimization, extra-gradient and Hamiltonian-gradient corrections reshape the stochastic vector field by modifying both stabilizing drift terms and curvature-induced noise.  In adaptive methods, normalization makes the noise scale enter the effective drift, so large or heavy-tailed noise changes not only the variance of the iterates, but also the speed at which they move.  In differentially private training, privacy noise is injected by design, and the optimizer determines how this exogenous noise affects both utility and tuning.  In distributed learning, compression noise is introduced before communication and therefore changes the server-side dynamics; sign compression, although biased, turns magnitude information into a normalized message and can thereby improve stability under the large- or heavy-tailed-gradient models studied.

\paragraph{Observable-preserving scaling laws are a systematic output of the framework.} The most immediately usable consequence of the framework is a family of observable-preserving scaling laws: quantitative rules that connect hyperparameters by preserving a specified SDE-level statistic in a principled way: the joint rescaling of $\eta$, $B$, $\theta$, and $\beta_{1,2}$ for AdamW across batch-size; the $\eta^\star \propto \varepsilon$ law of DP-SGD and the approximately $\varepsilon$-independent counterpart for DP-SignSGD; and the rules relating $\eta$, $B$, $\omega$, and $N$ for DCSGD and DSignSGD in the distributed setting. All of these share a single derivation pattern: identify the SDE-level quantity controlling speed, asymptotic loss, or stability; optimize or preserve that observable under the hyperparameter transformation of interest, and extract the functional dependence. The resulting predictions are checked on realistic architectures and are accurate in the experiments reported here. They are the most direct evidence that the SDE framework makes checkable numerical claims, and not only conceptual ones.

\paragraph{The right SDE is observable-dependent.} Most chapters use weak approximation as the bridge from discrete time to continuous time. Chapter~\ref{chap:l0l1} shows that this is not always the only criterion that matters. A continuous-time model can match weak moments and still fail to preserve the stability threshold of the discrete optimizer. This does not undermine the SDE viewpoint; it refines it. The SDE should be crafted to model the specific phenomenon of interest. For example, if one wants to study the stability of an algorithm under $(L_0,L_1)$-smoothness, the model must closely mimic the discrete loss expansion to recover the learning-rate restrictions that ensure stability. This observable-dependent view is the form of the methodology used in the thesis.

\paragraph{Generalization remains an important open interface.} Several chapters touch generalization indirectly: SAM is motivated by flatness and local robustness, adaptive methods change the stationary distribution around minima, and noise or compression changes the regions explored by the optimizer. However, the thesis does not provide a complete theory of test performance. Most SDE statements are about training dynamics, loss floors, covariance, stability, or hyperparameter scaling under explicit assumptions. Turning these quantities into generalization guarantees would require additional ingredients, such as data-dependent stability arguments, PAC-Bayesian bounds, margin or flatness measures that are invariant to reparameterization, or a model of how the training trajectory selects among interpolating solutions. A natural next step is therefore to connect the drift--diffusion quantities derived here to generalization observables, and to test which SDE-level descriptors are predictive of out-of-sample behavior rather than only of training dynamics.

\section{Limitations of Weak Approximation and the SDE Viewpoint}
\label{sec:conclusion-limitations}

The thesis deliberately uses SDEs as models, not as exact descriptions of the training dynamics.  This is the right level of ambition, but it also fixes the limits of the claims.  The weak approximation results behind most chapters are finite-time, distributional, and observable-dependent.  They compare expectations of smooth test functions under explicit regularity, moment, and small-step assumptions; they do not provide pathwise closeness to a mini-batch trajectory, uniform accuracy over all training times, or automatic control of nonsmooth quantities such as accuracy and early-stopping events. Appendix~\ref{app:weak_approx_scope_limitations} makes these qualifications explicit.

A second limitation is that weak approximation guarantees rely on assumptions such as global smoothness, polynomial-growth remainders, bounded moments, and sufficiently regular noise covariances.  Neural-network training can leave this regime through nonsmooth activations, normalization layers, generalized or $(L_0,L_1)$-smooth landscapes, heavy-tailed noise, or learning rates large enough that finite-step effects dominate.  The empirical validations in the thesis show that the resulting SDEs can remain predictive outside the most idealized settings, but they do not prove uniform validity for every architecture, dataset, or training protocol.

The most important methodological limitation is also the main lesson of Chapter~\ref{chap:l0l1}.  A model may match weak moments and still miss the discrete learning-rate threshold at which training becomes unstable.  In that case, the continuous-time model must be designed to preserve the stability-relevant loss expansion.  More generally, Brownian diffusion may be appropriate for covariance-level questions, higher-order SMEs for finite-step bias, L\'evy or other non-Gaussian models for heavy-tailed regimes, and stability-corrected models for learning-rate thresholds.  The SDE viewpoint is strongest when the observable, regime, and noise model are stated before the model is derived.

The conclusion is therefore selective rather than pessimistic.  A single SDE is not a universal replacement for a discrete optimizer.  But an explicitly scoped SDE can be an excellent diagnostic object: it tells us which drift, diffusion, scaling law, or stability quantity a mechanism would produce if the modeling assumptions are credible, and it gives predictions that can be checked on the original algorithm.  This observable-driven reading is the version of the SDE methodology that survives the limitations of weak approximation in the shape used in the literature so far.

\section{Outlook}
\label{sec:conclusion-outlook}

\paragraph{New optimizer families.} A more pressing extension targets optimizers whose structural ingredients lie outside the simple diagonal-adaptive, sign-based, and SAM-style families covered in this thesis. Muon~\citep{jordan2024muon} introduces an orthogonalized matrix-valued update via a Newton--Schulz iteration, and Shampoo and SOAP~\citep{gupta2018shampoo,vyas2024soap} rely on Kronecker-structured preconditioning; these methods are inherently non-diagonal, and an informative SDE analysis should preserve the matrix structure of the weights rather than flatten it away. Sophia~\citep{liu2024sophia} replaces Adam's diagonal second-moment preconditioner with a stochastic estimate of curvature combined with elementwise clipping. Each of these introduces a structural feature that the framework has yet to address. A second, complementary target is Riemannian and geometry-aware optimizers, which respect the constraints, invariances, or geometric structure of modern architectures; extending the SDE framework to manifold-valued optimizer dynamics would allow the flat-minima and stability analyses of this thesis to be carried out on the geometrically relevant object.

\paragraph{From analysis to design.} A more ambitious use of the methodology is to run it in reverse. Every SDE in this thesis was derived \emph{from} an existing algorithm; nothing in principle prevents one from starting with a \emph{desired} SDE --- one with a stationary distribution concentrated on flat minima, say, or one that is stable under a prescribed noise model --- and discretizing it to obtain a new optimizer. Turning the framework into a \emph{design} tool, rather than only an analysis tool, is the direction in which it is most likely to produce new optimizers rather than new explanations of old ones.

\section*{Closing remark}

The optimizers analyzed here are not endpoints. They are the examples on which a single continuous-time lens earned the right to be called a methodology. The more ambitious hope of this thesis is that when the next generation of training algorithms is proposed, a productive question to ask will already be a familiar one: \emph{what is its SDE, and what do its drift and its diffusion say?}

\cleardoublepage
\newgeometry{inner=25mm,outer=25mm,top=25mm,bottom=28mm,includehead,headheight=15pt}
\appendix
\part*{Appendices}
\addcontentsline{toc}{part}{Appendices}


\chapter{Stochastic Calculus Preliminaries}
\label{app:stoc_calculus}

This appendix collects the stochastic-calculus material used throughout the thesis.  The aim is not to reproduce a complete textbook treatment, but to make explicit the mathematical objects that are invoked in Chapter~\ref{chap:background} and in the technical appendices: filtered probability spaces, Brownian motion, It\^o stochastic integrals, It\^o processes, It\^o's Lemma, infinitesimal generators, existence and uniqueness of SDE solutions, Euler-Maruyama discretization, and the weak approximation/moment-matching framework used to derive stochastic modified equations.  Standard references for the background material include \citet{mao2007stochastic,karatzas2014brownian,IW}; the weak approximation viewpoint follows \citet{mil1986weak,li2017stochastic,li2019stochastic}.

Throughout the appendix, $T>0$ is a fixed finite time horizon.  Constants denoted by $C,K,K_1,\ldots$ may change from line to line, but are independent of the learning-rate parameter $\eta$ unless explicitly stated otherwise.  Vectors are column vectors, $\norm{\cdot}$ denotes the Euclidean norm for vectors and the Frobenius norm for matrices, and $A:B=\tr(A^\top B)$ denotes the Frobenius inner product.  If $a(x)=\sigma(x)\sigma(x)^\top$, then $a$ is the diffusion covariance.

\section{Probability Spaces, Filtrations, and Integrability}
\label{app:probability_filtrations}

\begin{definition}[Filtered probability space]
A \emph{filtered probability space} is a tuple
\[
    (\Omega,\mathcal F,\{\mathcal F_t\}_{t\ge 0},\Prob),
\]
where $(\Omega,\mathcal F,\Prob)$ is a probability space and $\{\mathcal F_t\}_{t\ge 0}$ is an increasing family of sub-$\sigma$-algebras: $\mathcal F_s\subseteq \mathcal F_t\subseteq \mathcal F$ whenever $0\le s\le t$. The $\sigma$-algebra $\mathcal F_t$ represents the information available up to time $t$.  We usually assume the \emph{usual conditions}: the filtration is right-continuous and $\mathcal F_0$ contains all $\Prob$-null sets.
\end{definition}

An event $E\in\mathcal F$ holds \emph{almost surely} if $\Prob(E)=1$.  A process $X=\{X_t\}_{t\ge0}$ is \emph{adapted} if $X_t$ is $\mathcal F_t$-measurable for every $t$.  It is \emph{progressively measurable} if, for every $t$, the map $(s,\omega)\mapsto X_s(\omega)$ restricted to $[0,t]\times\Omega$ is measurable with respect to the product $\sigma$-algebra $\mathcal B([0,t])\otimes\mathcal F_t$.  Progressively measurable processes are the natural integrands for It\^o stochastic integrals.

A random time $\tau:\Omega\to[0,\infty]$ is a \emph{stopping time} if $\{\tau\le t\}\in\mathcal F_t$ for every $t$.  Stopping times are useful when one localizes an argument to a bounded region, for example in SDEs whose coefficients are locally Lipschitz rather than globally Lipschitz.

For $p\ge1$ and a Euclidean space $E$, we use the following spaces.
\begin{itemize}[leftmargin=*]
    \item $L^p(\Omega;E)$ is the space of $E$-valued random variables $Y$ with $\E\norm{Y}^p<\infty$.
    \item $\mathcal M^p([0,T];E)$ is the space of progressively measurable $E$-valued processes $H$ with
    \[
        \E\int_0^T \norm{H_t}^p\,\diff t <\infty.
    \]
    \item $\mathcal S^p([0,T];E)$ is the space of continuous adapted $E$-valued processes $X$ with
    \[
        \E\sup_{0\le t\le T}\norm{X_t}^p<\infty.
    \]
\end{itemize}
When no ambiguity is possible, we write simply $\mathcal M^p$ and $\mathcal S^p$.

A process $M=\{M_t\}_{t\ge0}$ is a \emph{martingale} if it is adapted, $\E\norm{M_t}<\infty$ for every $t$, and
\[
    \E[M_t\mid \mathcal F_s]=M_s, \qquad 0\le s\le t.
\]
Stochastic integrals against Brownian motion are martingales under square-integrability conditions.  This is why the martingale term disappears after taking expectations in many It\^o calculations in the thesis.

\section{Brownian Motion}
\label{app:brownian_motion}

\begin{definition}[Brownian motion]
An $m$-dimensional Brownian motion, or Wiener process, with respect to $\{\mathcal F_t\}_{t\ge0}$ is an adapted process $W=\{W_t\}_{t\ge0}$ with values in $\R^m$ such that
\begin{enumerate}[leftmargin=*]
    \item $W_0=0$ almost surely;
    \item $t\mapsto W_t(\omega)$ is continuous for almost every $\omega$;
    \item for $0\le s<t$, the increment $W_t-W_s$ is independent of $\mathcal F_s$;
    \item for $0\le s<t$,
    \[
        W_t-W_s\sim\mathcal N(0,(t-s)I_m).
    \]
\end{enumerate}
\end{definition}

The most important scaling identity is
\begin{equation}
    W_{t+h}-W_t \stackrel{d}{=} \sqrt{h}\,Z,
    \qquad Z\sim\mathcal N(0,I_m),
    \label{app:eq:brownian_scaling}
\end{equation}
where $Z$ is independent of $\mathcal F_t$.  Thus Brownian increments have standard deviation of order $\sqrt{h}$, not order $h$.  This is the source of the $\sqrt{\eta}$ factor in optimizer SDEs: over one optimizer time step $h=\eta$,
\[
    \sqrt{\eta}\,\sigma(x)(W_{t+\eta}-W_t) \stackrel{d}{=} \eta\,\sigma(x)Z,
\]
which has the same order as the random part of a stochastic-gradient update.

For each coordinate $W^{(i)}$, the quadratic variation satisfies
\[
    [W^{(i)}]_t=t,
    \qquad
    [W^{(i)},W^{(j)}]_t=0 \quad (i\ne j).
\]
The differential shorthand for this is the It\^o table
\begin{equation}
    \diff W_t\,\diff W_t^\top = I_m\,\diff t,
    \qquad
    \diff t\,\diff W_t=0,
    \qquad
    (\diff t)^2=0.
    \label{app:eq:ito_table}
\end{equation}
This table is only a mnemonic for rigorous It\^o formula calculations, but it is a useful way to remember why second derivatives appear in It\^o's Lemma.

\section{The It\^o Integral}
\label{app:ito_integral}

The expression $\int_0^t H_s\,\diff W_s$ is not a Riemann--Stieltjes integral: Brownian paths have infinite variation on every interval.  The It\^o integral is instead defined as an $L^2$ limit of nonanticipating sums, where the integrand is evaluated using information available before the Brownian increment is observed.

First consider a simple progressively measurable process
\[
    H_s=\sum_{\ell=0}^{n-1} H_\ell\,\mathbf 1_{(t_\ell,t_{\ell+1}]}(s), \qquad 0=t_0<t_1<\cdots<t_n=T,
\]
where each $H_\ell$ is $\mathcal F_{t_\ell}$-measurable and takes values in $\R^{d\times m}$.  Its It\^o integral is
\begin{equation}
    \int_0^T H_s\,\diff W_s
    :=
    \sum_{\ell=0}^{n-1} H_\ell\bigl(W_{t_{\ell+1}}-W_{t_\ell}\bigr).
    \label{app:eq:simple_ito_integral}
\end{equation}
The nonanticipating choice $H_\ell$ rather than, say, $H_{\ell+1}$ is essential.  It makes the integral a martingale and gives the It\^o Isometry.

\begin{theorem}[It\^o Isometry]
\label{app:thm:ito_isometry}
If $H\in \mathcal M^2([0,T];\R^{d\times m})$, then the It\^o integral $\int_0^T H_s\,\diff W_s$ is well-defined as the $L^2$ limit of integrals of simple processes and satisfies
\begin{equation}
    \E\left\|\int_0^T H_s\,\diff W_s\right\|^2
    =
    \E\int_0^T \norm{H_s}_F^2\,\diff s.
    \label{app:eq:ito_isometry}
\end{equation}
Moreover,
\[
    M_t:=\int_0^t H_s\,\diff W_s
\]
is a square-integrable martingale with $\E M_t=0$.
\end{theorem}

The matrix covariance version is also useful.  If $H\in\mathcal M^2([0,T];\R^{d\times m})$, then
\begin{equation}
    \E\left[
        \left(\int_0^T H_s\,\diff W_s\right)
        \left(\int_0^T H_s\,\diff W_s\right)^\top
    \right]
    =
    \E\int_0^T H_s H_s^\top\,\diff s.
    \label{app:eq:ito_covariance_isometry}
\end{equation}
Thus, over a short interval on which $H_s\approx H_t$,
\[
    \int_t^{t+h} H_s\,\diff W_s \approx H_t(W_{t+h}-W_t), \qquad \operatorname{Cov}\approx h H_tH_t^\top.
\]
This identity is the rigorous counterpart of the moment-matching calculation used in Chapter~\ref{chap:background}.

\section{It\^o Processes and It\^o's Lemma}
\label{app:ito}

\begin{definition}[It\^o process]
\label{app:def:ito_process}
Let $W$ be an $m$-dimensional Brownian motion.  A continuous adapted process $X=\{X_t\}_{t\in[0,T]}$ with values in $\R^d$ is an \emph{It\^o process} if there exist $b\in\mathcal M^1([0,T];\R^d)$ and $\sigma\in\mathcal M^2([0,T];\R^{d\times m})$ such that
\begin{equation}
    X_t
    =X_0+
    \int_0^t b_s\,\diff s+
    \int_0^t \sigma_s\,\diff W_s,
    \qquad 0\le t\le T.
    \label{app:eq:ito_process_integral}
\end{equation}
We write this in differential form as
\begin{equation}
    \diff X_t=b_t\,\diff t+\sigma_t\,\diff W_t.
    \label{app:eq:stoc_diff}
\end{equation}
\end{definition}

The finite-variation part $\int_0^t b_s\,\diff s$ has no quadratic variation.  The stochastic part does.  In particular, the quadratic covariation of the coordinates of $X$ is
\begin{equation}
    \diff [X^{(i)},X^{(j)}]_t
    = (\sigma_t\sigma_t^\top)_{ij}\,\diff t.
    \label{app:eq:ito_process_quadratic_variation}
\end{equation}

\begin{theorem}[It\^o's Lemma]
\label{app:thm:ito_lemma}
Let $X_t$ be an It\^o process satisfying $\diff X_t=b_t\,\diff t+\sigma_t\,\diff W_t$, where $X_t\in\R^d$ and $W_t\in\R^m$.  Let $g:\R^d\times[0,T]\to\R$ be continuously differentiable in time and twice continuously differentiable in space.  Then $g(X_t,t)$ is an It\^o process and
\begin{equation}
\begin{aligned}
    \diff g(X_t,t)
    ={}& \partial_t g(X_t,t)\,\diff t
    +\left\langle \nabla g(X_t,t), b_t\right\rangle\diff t \\
    &\quad
    +\frac12\tr\!\left(
        \sigma_t\sigma_t^\top \nabla^2 g(X_t,t)
    \right)\diff t
    +\left\langle \nabla g(X_t,t),\sigma_t\,\diff W_t\right\rangle.
\end{aligned}
\label{app:eq:ito_lemma}
\end{equation}
Equivalently, in coordinates,
\begin{equation}
\begin{aligned}
    \diff g(X_t,t)
    ={}& \partial_t g(X_t,t)\,\diff t
    +\sum_{i=1}^d \partial_i g(X_t,t)b_{t,i}\,\diff t \\
    &\quad
    +\frac12\sum_{i,j=1}^d
    (\sigma_t\sigma_t^\top)_{ij}\partial_{ij}^2g(X_t,t)\,\diff t
    +\sum_{r=1}^m\sum_{i=1}^d
    \partial_i g(X_t,t)\sigma_{t,ir}\,\diff W_t^{(r)}.
\end{aligned}
\end{equation}
\end{theorem}

The ordinary chain rule would only contain the first-order term $\langle \nabla g,b\rangle\diff t$ and the stochastic differential $\langle\nabla g,\sigma\diff W\rangle$.  The additional Hessian term is created by the quadratic variation of Brownian motion.  In optimizer SDEs, this is the term through which noise geometry and loss curvature interact.

\begin{remark}[Vector-valued functions]
If $g:\R^d\times[0,T]\to\R^r$, then It\^o's Lemma applies component-wise.  This is used when the state contains auxiliary variables such as momentum, adaptive moments, clipping states, or client variables.
\end{remark}

\section{Generators, Dynkin's Formula, and Laws}
\label{app:generators_laws}

Consider the time-homogeneous SDE
\begin{equation}
    \diff X_t=b(X_t)\,\diff t+\sigma(X_t)\,\diff W_t,
    \qquad X_0=x,
    \label{app:eq:time_homogeneous_sde}
\end{equation}
and set $a(x)=\sigma(x)\sigma(x)^\top$.  For a smooth observable $g:\R^d\to\R$, the \emph{infinitesimal generator} is
\begin{equation}
    \mathcal L g(x)
    =\left\langle \nabla g(x),b(x)\right\rangle
    +\frac12\tr\!\left(a(x)\nabla^2g(x)\right).
    \label{app:eq:generator}
\end{equation}
It\^o's Lemma can be written compactly as
\begin{equation}
    \diff g(X_t)
    =\mathcal L g(X_t)\,\diff t
    +\left\langle \nabla g(X_t),\sigma(X_t)\,\diff W_t\right\rangle.
    \label{app:eq:ito_generator_form}
\end{equation}
Taking expectations and using the martingale property gives \emph{Dynkin's formula}:
\begin{equation}
    \E g(X_t)
    =g(x)+\E\int_0^t \mathcal L g(X_s)\,\diff s.
    \label{app:eq:dynkin_formula}
\end{equation}
When the derivative exists,
\begin{equation}
    \frac{\diff}{\diff t}\E g(X_t)=\E[\mathcal L g(X_t)].
    \label{app:eq:expected_observable_evolution}
\end{equation}

For the small-noise SDEs used in stochastic optimization,
\begin{equation}
    \diff X_t=b(X_t)\,\diff t+\sqrt{\eta}\,\sigma(X_t)\,\diff W_t,
    \qquad a(x)=\sigma(x)\sigma(x)^\top,
    \label{app:eq:small_noise_sde_generator_section}
\end{equation}
the generator becomes
\begin{equation}
    \mathcal L_\eta g(x)
    =\left\langle \nabla g(x),b(x)\right\rangle
    +\frac{\eta}{2}\tr\!\left(a(x)\nabla^2g(x)\right).
    \label{app:eq:small_noise_generator}
\end{equation}
This is the operator behind essentially all loss, distance, stationary-covariance, and scaling-law computations in the thesis.

\begin{example}[Objective-value evolution]
\label{app:ex:objective_value_evolution}
Let
\[
    \diff X_t=-\nabla f(X_t)\,\diff t+ \sqrt{\eta}\,\Sigma(X_t)^{1/2}\,\diff W_t.
\]
Applying \eqref{app:eq:small_noise_generator} to $g=f$ gives
\begin{equation}
    \frac{\diff}{\diff t}\E f(X_t)
    =-\E\norm{\nabla f(X_t)}^2
    +\frac{\eta}{2}\E\tr\!\left(
        \Sigma(X_t)\nabla^2 f(X_t)
    \right).
    \label{app:eq:sgd_loss_evolution_appendix}
\end{equation}
If $f$ satisfies the Polyak--Lojasiewicz inequality $\norm{\nabla f(x)}^2\ge 2\mu(f(x)-f^*)$ and if $\tr(\Sigma(x)\nabla^2 f(x))\le R$ for all $x$, then
\begin{equation}
    \E[f(X_t)-f^*]
    \le
    e^{-2\mu t}(f(x_0)-f^*)
    +\frac{\eta R}{4\mu}\bigl(1-e^{-2\mu t}\bigr).
    \label{app:eq:pl_loss_bound_appendix}
\end{equation}
For example, if $f$ is $L$-smooth and $\tr\Sigma(x)\le \sigma^2$, then one may take $R=L\sigma^2$.  This bound shows the usual SDE tradeoff: the drift contracts toward a minimum, while the diffusion creates an $\bigO(\eta)$ fluctuation floor.
\end{example}

\begin{example}[Squared-distance evolution]
\label{app:ex:squared_distance_evolution}
For $g(x)=\frac12\norm{x-x^*}^2$ and the small-noise SDE \eqref{app:eq:small_noise_sde_generator_section},
\begin{equation}
    \frac{\diff}{\diff t}\E\frac12\norm{X_t-x^*}^2
    =
    \E\left\langle X_t-x^*,b(X_t)\right\rangle
    +\frac{\eta}{2}\E\tr\bigl(a(X_t)\bigr).
    \label{app:eq:squared_distance_evolution_appendix}
\end{equation}
This is the continuous-time analogue of the standard one-step squared-distance recursion used in stochastic optimization.
\end{example}

The generator also describes the evolution of the law of $X_t$.  Let $p_t$ be a density of $X_t$ and assume enough smoothness and decay at infinity to integrate by parts.  The density solves the Fokker--Planck, or forward Kolmogorov, equation
\begin{equation}
    \partial_t p_t(x)
    =-\sum_{i=1}^d \partial_i\bigl(b_i(x)p_t(x)\bigr)
    +\frac12\sum_{i,j=1}^d
    \partial_{ij}^2\bigl(a_{ij}(x)p_t(x)\bigr).
    \label{app:eq:fokker_planck}
\end{equation}
For the small-noise SDE \eqref{app:eq:small_noise_sde_generator_section}, the second term is multiplied by $\eta$.  This is the formal version of the statement that an SDE transports a probability distribution rather than a single deterministic point.

\section{Stochastic Differential Equations}
\label{app:sde}

An It\^o SDE is an equation of the form
\begin{equation}
    \diff X_t=b(X_t,t)\,\diff t+
    \sigma(X_t,t)\,\diff W_t,
    \qquad X_0=x_0,
    \label{app:eq:sde_general}
\end{equation}
where $X_t\in\R^d$, $W_t\in\R^m$, $b:\R^d\times[0,T]\to\R^d$, and $\sigma:\R^d\times[0,T]\to\R^{d\times m}$.

\begin{definition}[Strong solution]
\label{app:def:sde_solution}
Let $W$ be an $m$-dimensional Brownian motion on a filtered probability space.  A process $X=\{X_t\}_{t\in[0,T]}$ is a strong solution of \eqref{app:eq:sde_general} if
\begin{enumerate}[leftmargin=*]
    \item $X$ is continuous and adapted;
    \item $b(X_t,t)\in\mathcal M^1([0,T];\R^d)$ and $\sigma(X_t,t)\in\mathcal M^2([0,T];\R^{d\times m})$;
    \item for every $t\in[0,T]$,
    \begin{equation}
        X_t=x_0+
        \int_0^t b(X_s,s)\,\diff s+
        \int_0^t \sigma(X_s,s)\,\diff W_s
        \qquad\text{a.s.}
        \label{app:eq:sde_integral_solution}
    \end{equation}
\end{enumerate}
The solution is \emph{pathwise unique} if any two solutions driven by the same Brownian motion and with the same initial condition are indistinguishable:
\[
    \Prob\{X_t=Y_t \text{ for all }0\le t\le T\}=1.
\]
\end{definition}

A \emph{weak solution} allows the probability space and Brownian motion themselves to be part of the unknown.  This terminology is unrelated to \emph{weak approximation} in Section~\ref{app:weak_approximation_framework}: weak approximation compares expectations of test functions of two processes, whereas weak solution concerns the construction of a process solving a given SDE.

\begin{theorem}[Existence and uniqueness under global Lipschitz and growth conditions]
\label{app:thm:sde_existence_uniqueness_global}
Assume that $b$ and $\sigma$ are Borel measurable and that there exist constants $\bar K,K>0$ such that, for all $x,y\in\R^d$ and $t\in[0,T]$,
\begin{equation}
    \norm{b(x,t)-b(y,t)}^2
    +\norm{\sigma(x,t)-\sigma(y,t)}^2
    \le \bar K\norm{x-y}^2.
\label{app:eq:global_lipschitz_condition}
\end{equation}
\begin{equation}
    \norm{b(x,t)}^2+\norm{\sigma(x,t)}^2
    \le K(1+\norm{x}^2).
\label{app:eq:linear_growth_condition}
\end{equation}
If $X_0\in L^2(\Omega;\R^d)$ is independent of future Brownian increments, then \eqref{app:eq:sde_general} admits a unique strong solution on $[0,T]$.  Moreover,
\begin{equation}
    \E\sup_{0\le t\le T}\norm{X_t}^2
    \le C_T\bigl(1+\E\norm{X_0}^2\bigr),
    \label{app:eq:sde_second_moment_bound}
\end{equation}
where $C_T$ depends on $T,K,\bar K$ but not on the particular Brownian path.
\end{theorem}

The global assumptions in Theorem~\ref{app:thm:sde_existence_uniqueness_global} are strong but convenient.  They are exactly the kind of assumptions used in many weak approximation proofs to avoid explosion and to justify Taylor expansions under the expectation.  In applications to neural-network losses, one often treats these assumptions as local conditions on the region visited by the dynamics or uses Lyapunov arguments to prevent explosion.

\begin{theorem}[Local well-posedness with a Lyapunov bound]
\label{app:thm:local_wellposedness_lyapunov}
Suppose $b$ and $\sigma$ are locally Lipschitz in $x$, uniformly on compact time intervals. Assume there exists a nonnegative $C^2$ function $V:\R^d\to\R$ with $V(x)\to\infty$ as $\norm{x}\to\infty$ and a constant $C>0$ such that
\begin{equation}
    \partial_t V(x,t)+\langle \nabla V(x),b(x,t)\rangle
    +\frac12\tr\!\left(\sigma(x,t)\sigma(x,t)^\top\nabla^2 V(x)\right)
    \le C(1+V(x))
    \label{app:eq:lyapunov_nonexplosion}
\end{equation}
for all $x,t$ for which the expression is defined.  Then the local strong solution is nonexplosive on $[0,T]$.  In particular, local Lipschitzness plus a Lyapunov estimate can replace the global Lipschitz condition in many SDE arguments.
\end{theorem}

\begin{remark}[Choice of diffusion square root]
\label{app:rem:diffusion_square_root}
Weak calculations depend on $\sigma$ only through $a=\sigma\sigma^\top$.  Therefore, if a stochastic-gradient calculation produces a positive semidefinite covariance matrix $\Sigma(x)$, any measurable matrix square root $\sigma(x)$ satisfying $\sigma(x)\sigma(x)^\top=\Sigma(x)$ gives the same generator.  For technical weak approximation proofs one may need a smooth, globally Lipschitz diffusion. When $\Sigma$ is singular or nonsmooth, a common device is to mollify or regularize the covariance, for example by replacing $\Sigma$ by $\Sigma_\varepsilon=\nu_\varepsilon*\Sigma+\varepsilon I$ and sending $\varepsilon\downarrow0$ after obtaining estimates.  This is the role of the mollification parameter in the framework of \citet{li2019stochastic}.
\end{remark}

\section{Numerical Approximation via Euler-Maruyama}
\label{app:euler_maruyama}

The simplest time-discretization of \eqref{app:eq:sde_general} is the Euler-Maruyama method.  Let $\Delta t>0$, $t_k=k\Delta t$, and let $Z_k\sim\mathcal N(0,I_m)$ be i.i.d.  Since $W_{t_{k+1}}-W_{t_k}\stackrel{d}{=}\sqrt{\Delta t}\,Z_k$, Euler-Maruyama is
\begin{equation}
    \widehat X_{k+1}
    =\widehat X_k
    +\Delta t\,b(\widehat X_k,t_k)
    +\sqrt{\Delta t}\,\sigma(\widehat X_k,t_k)Z_k.
    \label{app:eq:euler_maruyama}
\end{equation}
For the optimizer small-noise SDE
\[
    \diff X_t=b(X_t,t)\,\diff t+ \sqrt{\eta}\,\sigma(X_t,t)\,\diff W_t,
\]
the corresponding Euler-Maruyama update is
\begin{equation}
    \widehat X_{k+1}
    =\widehat X_k
    +\Delta t\,b(\widehat X_k,t_k)
    +\sqrt{\eta\Delta t}\,\sigma(\widehat X_k,t_k)Z_k.
    \label{app:eq:euler_maruyama_small_noise}
\end{equation}
If one takes $\Delta t=\eta$, the stochastic increment has size $\eta\sigma Z_k$, matching the size of one stochastic-gradient step.

\begin{algorithm}[t]
\caption{Euler-Maruyama Integration Method for SDEs}
\label{app:algo:euler_maruyama}
\begin{algorithmic}[1]
    \Require Drift $b$, diffusion $\sigma$, initial state $x_0$, time horizon $T$, stepsize $\Delta t$, Brownian dimension $m$
    \Ensure Approximate sample path $(\widehat X_k)_{0\le k\le N}$, where $N=\lfloor T/\Delta t\rfloor$
    \State Initialize $\widehat X_0\gets x_0$
    \For{$k=0,1,\ldots,N-1$}
        \State Set $t_k\gets k\Delta t$
        \State Sample $Z_k\sim\mathcal N(0,I_m)$ independently
        \State Update
        \[
            \widehat X_{k+1}
            \gets
            \widehat X_k
            +\Delta t\,b(\widehat X_k,t_k)
            +\sqrt{\Delta t}\,\sigma(\widehat X_k,t_k)Z_k
        \]
    \EndFor
\end{algorithmic}
\end{algorithm}

Under standard smoothness and growth assumptions, Euler-Maruyama has strong order $1/2$ and weak order $1$ for ordinary SDE discretization problems; see \citet{higham2001algorithmic,milstein2013numerical}.  In this thesis the method is used mainly in two ways.  First, it gives the intuition behind moment matching: an SDE step over an interval of length $\eta$ has Gaussian increment with covariance dictated by $\eta\,\sigma\sigma^\top$ or $\eta^2\sigma\sigma^\top$ in the small-noise scaling.  Second, it is used empirically to simulate derived SDEs and compare their observables with those of the discrete optimizers.

\section{Weak Approximation and Moment Matching}
\label{app:weak_approximation_framework}

This section records the formal bridge from a discrete stochastic optimizer to an SDE.  The central idea is local-to-global: if the one-step moments of the optimizer and the one-step moments of the candidate SDE agree to sufficiently high order in $\eta$, then expectations of smooth test functions remain close over a fixed time horizon.

\subsection{Test functions and polynomial-growth remainders}
\label{app:polynomial_growth_remainders}

Let $\mathcal G$ denote the class of continuous functions $g:\R^d\to\R$ with at most polynomial growth: there exist constants $k_1,k_2>0$ such that
\begin{equation}
    \abs{g(x)}\le k_1(1+\norm{x}^2)^{k_2},
    \qquad x\in\R^d.
    \label{app:eq:G_polynomial_growth}
\end{equation}
For an integer $q\ge0$, let $\mathcal G^q$ be the class of functions whose partial derivatives up to order $q$ exist, are continuous, and belong to $\mathcal G$.  When a function depends on parameters such as $\eta$, we say it belongs to $\mathcal G^q$ \emph{uniformly} if the polynomial-growth constants can be chosen independently of those parameters.

We use the following convention throughout the SDE derivations.  A remainder $R_\eta(x)$ is $\bigO(\eta^p)$ if there exists $K\in\mathcal G$, independent of $\eta$, such that
\begin{equation}
    \abs{R_\eta(x)}\le K(x)\eta^p
    \label{app:eq:polynomial_growth_big_o}
\end{equation}
for all sufficiently small $\eta$.  This convention is stronger than pointwise big-$O$ notation because it keeps track of the growth needed to take expectations and sum local errors over $\bigO(1/\eta)$ steps.

For multi-indices $\beta=(\beta_1,\ldots,\beta_d)$, we write $\abs{\beta}=\beta_1+\cdots+\beta_d$, $\beta!=\beta_1!\cdots\beta_d!$, and
\[
    D^\beta g =\frac{\partial^{\abs{\beta}}g}{
        \partial x_1^{\beta_1}\cdots \partial x_d^{\beta_d}}.
\]

\subsection{Regularity assumptions on the objective}
\label{app:objective_regular_assumptions}

For the finite-sum objective used in Chapter~\ref{chap:background}, the thesis appendices repeatedly work under the following version of the regularity assumptions used in the stochastic-modified-equation framework of \citet{li2017stochastic,li2019stochastic}.  The condition is intentionally strong: it is a convenient sufficient condition for Taylor expansions, polynomial-growth remainders, existence of the candidate SDE, and bounded moments of the discrete iterates.

\begin{assumption}[Regularity of the finite-sum objective]
\label{app:ass:regularity_f}
Let
\[
    f(x)=\frac1N\sum_{i=1}^N f_i(x), \qquad f_i:\R^d\to\R.
\]
Assume that the following conditions hold.
\begin{enumerate}[leftmargin=*]
    \item $f,f_i\in \mathcal{C}_b^8(\R^d;\R)$ for every $i=1,\ldots,N$, where $\mathcal{C}_b^8$ denotes functions whose partial derivatives up to order eight are continuous and bounded.
    \item $f$, each $f_i$, and all their partial derivatives up to order $7$ belong to $\mathcal G$.
    \item The gradients are globally Lipschitz: there exists $L>0$ such that, for all $u,v\in\R^d$,
    \[
        \norm{\nabla f(u)-\nabla f(v)} +\sum_{i=1}^N\norm{\nabla f_i(u)-\nabla f_i(v)} \le L\norm{u-v}.
    \]
    \item The gradients have at most affine growth: there exists $M>0$ such that, for all $x\in\R^d$,
    \[
        \norm{\nabla f(x)}+ \sum_{i=1}^N\norm{\nabla f_i(x)} \le M(1+\norm{x}).
    \]
\end{enumerate}
\end{assumption}

In the more general stochastic-objective formulation of \citet{li2019stochastic}, one instead starts from random functions $f_\gamma$.  A typical base assumption is that $f_\gamma(x)\in L^1$, that $f_\gamma$ is almost surely differentiable with a locally integrable dominating bound for the gradient, and that $\nabla f_\gamma(x)\in L^2$.  These conditions ensure that $f(x)=\E f_\gamma(x)$ is well-defined and that $\nabla f(x)=\E\nabla f_\gamma(x)$.  Assumption~\ref{app:ass:regularity_f} is the finite-sum specialization used in the thesis when applying the moment-matching theorem.

\subsection{Definition of weak approximation}
\label{app:def_weak_approx_subsection}

\begin{definition}[$\alpha$-order weak approximation]
\label{app:def:weak_approximation}
Let $T>0$, $0<\eta<1$, and $N=\lfloor T/\eta\rfloor$.  Let $(x_k)_{k=0,\ldots,N}$ be a discrete stochastic process and let $(X_t)_{t\in[0,T]}$ be a continuous-time process.  We say that $X$ is an \emph{$\alpha$-order weak approximation} of $x$ on $[0,T]$ if, for the prescribed class of smooth polynomial-growth test functions $g$, there exists $C_g>0$, independent of $\eta$, such that
\begin{equation}
    \max_{k=0,\ldots,N}
    \abs{\E g(x_k)-\E g(X_{k\eta})}
    \le C_g\eta^\alpha.
    \label{app:eq:weak_approximation_definition}
\end{equation}
\end{definition}

The approximation is weak because it compares expectations of observables, not individual sample paths.  The mini-batch process and the Brownian process need not live on the same probability space.  This is why weak approximation is well matched to optimizer SDEs: the SDE is meant to reproduce distributional effects such as moments, expected losses, stationary covariances, and scaling laws, not the exact sequence of random mini-batches.

\subsection{The local-to-global principle}
\label{app:local_to_global_weak_approx}

Let the discrete algorithm be started at $x$ and write its one-step increment as
\begin{equation}
    \bar\Delta(x):=x_1-x.
    \label{app:eq:discrete_increment_appendix}
\end{equation}
Let the candidate SDE be started at the same point $X_0=x$ and write its increment over one optimizer time step as
\begin{equation}
    \Delta(x):=X_\eta-x.
    \label{app:eq:sde_increment_appendix}
\end{equation}
The weak approximation proof expands $\E[g(x+\bar\Delta(x))]$ and $\E[g(x+\Delta(x))]$ in Taylor series and compares the moments of $\bar\Delta$ and $\Delta$.  The following theorem is a thesis-level version of the Milstein local-to-global result used in \citet{li2017stochastic,li2019stochastic}.

\begin{theorem}[Moment matching implies weak approximation]
\label{app:thm:milstein_moment_matching}
Fix $\alpha\in\mathbb N$ and $T>0$.  Assume Assumption~\ref{app:ass:regularity_f} and the additional moment and coefficient bounds needed to justify Taylor expansions of test functions in $\mathcal G^q$ for a sufficiently large $q$.  Suppose that for every starting point $x$ and every coordinate selection $i_1,\ldots,i_s\in\{1,\ldots,d\}$,
\begin{equation}
    \abs{
    \E\prod_{\ell=1}^s \Delta_{i_\ell}(x)
    -
    \E\prod_{\ell=1}^s \bar\Delta_{i_\ell}(x)
    }
    \le K_1(x)\eta^{\alpha+1},
    \qquad 1\le s\le 2\alpha+1,
    \label{app:eq:milstein_moment_condition_1}
\end{equation}
for some $K_1\in\mathcal G$, and that the discrete increment has the absolute moment bound
\begin{equation}
    \E\prod_{\ell=1}^{2\alpha+2}
    \abs{\bar\Delta_{i_\ell}(x)}
    \le K_2(x)\eta^{\alpha+1}
    \label{app:eq:milstein_moment_condition_2}
\end{equation}
for some $K_2\in\mathcal G$.  Then, for every admissible test function $g$, there exists $C_g>0$, independent of $\eta$, such that
\begin{equation}
    \max_{k=0,\ldots,\lfloor T/\eta\rfloor}
    \abs{\E g(x_k)-\E g(X_{k\eta})}
    \le C_g\eta^\alpha.
    \label{app:eq:milstein_global_conclusion}
\end{equation}
\end{theorem}

The important point is the loss of one power of $\eta$.  A one-step error of order $\bigO(\eta^{\alpha+1})$ accumulates over $\bigO(T/\eta)$ steps into a finite-time error of order $\bigO(\eta^\alpha)$.

For most first-order SDE derivations in the thesis, the following simpler corollary is the working form.

\begin{corollary}[First-order working criterion]
\label{app:cor:first_order_moment_matching}
Under Assumption~\ref{app:ass:regularity_f} and the same remaining assumptions as Theorem~\ref{app:thm:milstein_moment_matching}, let $\alpha=1$.  If the SDE and the discrete algorithm satisfy
\begin{equation}
    \abs{\E\Delta_i(x)-\E\bar\Delta_i(x)}
    \le K_1(x)\eta^2.
\label{app:eq:first_order_match_mean}
\end{equation}
\begin{equation}
    \abs{\E\Delta_i(x)\Delta_j(x)-\E\bar\Delta_i(x)\bar\Delta_j(x)}
    \le K_2(x)\eta^2.
\label{app:eq:first_order_match_second}
\end{equation}
\begin{equation}
    \abs{\E\prod_{\ell=1}^s\Delta_{i_\ell}(x)
    -\E\prod_{\ell=1}^s\bar\Delta_{i_\ell}(x)}
    \le K_3(x)\eta^2,
    \qquad s\ge3.
\label{app:eq:first_order_match_higher}
\end{equation}
and the required absolute moments of $\bar\Delta$ are also $\bigO(\eta^2)$ in the sense of \eqref{app:eq:polynomial_growth_big_o}, then the candidate SDE is a first-order weak approximation:
\begin{equation}
    \max_{k=0,\ldots,\lfloor T/\eta\rfloor}
    \abs{\E g(x_k)-\E g(X_{k\eta})}
    \le C_g\eta.
    \label{app:eq:first_order_weak_conclusion}
\end{equation}
In many optimizer derivations the second-moment difference is in fact $\bigO(\eta^3)$ once the leading covariance is matched, but $\bigO(\eta^2)$ is already sufficient for a first-order weak approximation.
\end{corollary}

\subsection{Scope and failure modes of weak approximation}
\label{app:weak_approx_scope_limitations}

The theorem above is useful precisely because it is conditional.  It says that if the local moment expansion is valid, if the relevant polynomial-growth bounds hold, and if the candidate SDE is well posed on the time interval of interest, then expectations of smooth observables agree up to the stated order.  It does not say that the discrete optimizer and the SDE are interchangeable objects.

\paragraph{What the theorem controls.} Weak approximation controls quantities of the form $\E g(x_k)$ for admissible smooth test functions $g$.  Linear and quadratic test functions give means and covariances; smooth loss functions give expected loss estimates; local quadratic observables give information about covariance near a minimizer.  The theorem does not control a particular mini-batch trajectory, a realized oscillation, a first hitting time, or a path-dependent event unless that event is first converted into an admissible smooth observable with a usable error constant.  This is the sense in which optimizer SDEs are distributional models rather than sample-path replicas.

\paragraph{The $\sqrt\eta$ diffusion is a finite-step model.} For SGD with fixed gradient-noise covariance, sending $\eta\to0$ without rescaling the noise produces gradient flow.  The stochastic modified equation convention instead keeps $\eta$ inside the SDE through a diffusion coefficient of order $\sqrt\eta$.  Thus one should read the SGD SDE not as a single limiting equation independent of the learning rate, but as a family of learning-rate-dependent models.  The first-order theorem then states that the member of this family indexed by a given small $\eta$ matches the discrete process up to an $\bigO(\eta)$ weak error on a fixed horizon.  Predictions made at moderate or large learning rates are therefore extrapolations whose fidelity must be checked.

\paragraph{Finite horizon and long-time behavior.} The local-to-global proof sums $\bigO(\eta^{\alpha+1})$ one-step errors over $\bigO(T/\eta)$ steps.  The resulting constant may grow with $T$, with the dimension, and with the regularity constants of the coefficients and the test function.  Consequently, the classical result does not by itself give invariant-measure accuracy, metastability, or uniform-in-time control.  Uniform-in-time diffusion approximations are possible in more structured settings, such as strongly convex or locally strongly convex problems \citep{li2022uniform}.

\paragraph{Regularity and boundedness assumptions.} Assumption~\ref{app:ass:regularity_f} is a sufficient condition for the technical steps in the proof.  It is not a faithful global description of every practical loss.  ReLU networks are nonsmooth, normalization layers can create singularities, and modern losses are often better modeled by generalized smoothness, affine variance, or $(L_0,L_1)$-smoothness than by a single global Lipschitz constant \citep{zhang2019gradient,crawshaw2022robustness}. Mollification and localization can relax smoothness requirements, but they typically leave a boundedness or non-explosion condition that has to be justified by a separate argument. This is why the chapters state algorithm-specific assumptions rather than treating Theorem~\ref{app:thm:milstein_moment_matching} as a black-box guarantee for all networks.

\paragraph{Test-function mismatch.} Many downstream quantities are not smooth polynomial-growth observables.  Classification accuracy, zero-one loss, stopping rules, and some notions of generalization fall outside the classical weak theorem.  Moreover, even when an observable is smooth, the constant $C_g$ in \eqref{app:eq:weak_approximation_definition} depends on the size of derivatives and growth bounds of $g$.  A theorem that is informative for low-order moments can be vacuous for a sharply localized observable that tries to distinguish nearby distributions.  This creates a non-identifiability issue: two stochastic processes may agree on the performance curves one plots while differing in the mechanism that produced them \citep{Li2021validity}.

\paragraph{Finite-step effects and stability.} Weak approximation treats finite-step errors as terms to be controlled.  In several regimes those terms are the phenomenon one wants to understand.  Large learning rates, scale invariance, normalization layers, and edge-of-stability behavior can make the discrete stepsize determine the qualitative dynamics.  In such cases a higher-order SME may improve a Taylor expansion without preserving the relevant discrete property.  Chapter~\ref{chap:l0l1} exhibits this explicitly: under $(L_0,L_1)$-smoothness, classical first- and second-order continuous-time models can miss the discrete stability threshold, so the model must be constructed to be stability-corrected rather than merely moment-matched.

\paragraph{Noise and sampling misspecification.} Brownian diffusion is appropriate when the accumulated stochastic increment is well represented by its low-order moments.  This modeling choice becomes questionable when the noise is heavy-tailed, strongly state-dependent, singular, clipped, compressed, or generated by an adaptive preconditioner.  The literature contains both covariance-matched Brownian models and alternatives based on non-Gaussian or L\'evy noise \citep{simsekli2019tailindex,gurbuzbalaban2021heavy,csimcsekli2019heavy,zhou2020towards,kunstner2024heavy}. A separate issue is sampling: the cleanest theorem assumes independent randomness across steps, whereas practical training often uses epoch-wise reshuffling or other correlated sampling schemes.

\section{Shared Regularity Lemmas for Sign-Type SDEs}
\label{app:shared_sign_regularities}

The adaptive-method and distributed-sign appendices both need the same two technical facts: expectations of bounded functions of a smooth-noise gradient inherit enough regularity, and square roots of positive-definite covariance matrices have controlled derivatives.  The statements below keep the original technical assumptions but use one appendix-level label per result, so that later cross-references do not require multiple labels for the same environment.

\subsection{Technical Results}
In this subsection, we provide some results that will be instrumental in the derivation of the SDEs.

\begin{lemma}[Smooth densities preserve regularity]
\label{app:lem:smooth_density_regularities}
Assume the existence of a probability density $g_x$ of the gradient noise $Z(x)$ for all $x$ and require that
\[
    g:\mathbb{R}^{n}\times \mathbb{R}^{n}\rightarrow [0,\infty),
    \qquad (x,y)\mapsto g_x(y),
\]
belongs to $C^{8}(\mathbb{R}^{n}\times \mathbb{R}^{n})$ such that all partial derivatives of $g$ up to order $8$ are integrable with respect to $y$ and such that their $L^{1}$-norms are uniformly bounded in $x$.  Further, let $f\in C^{8}(\mathbb{R}^{n})$ and let $h:\mathbb{R}^{n}\rightarrow \mathbb{R}$ be a bounded Borel measurable function.  Define the function $k$ by
\[
    k(x)=\mathbb{E}\left[ h(\nabla f_{\gamma}(x))\right].
\]
Then there exists a version $\widehat{k}$ of $k$ with $\widehat{k}\in C_b^7(\mathbb{R}^{n})$.
\end{lemma}

\begin{proof}
Let $\varphi$ be smooth and compactly supported.  Then for all multi-indices $\beta$ with $|\beta|\leq 8$, substitution, Fubini's theorem, and integration by parts imply that
\begin{eqnarray*}
\int_{\mathbb{R}^{n}} k(x)\partial_\beta^{|\beta|}\varphi(x)\,dx
&=&\int_{\mathbb{R}^{n}}\mathbb{E}\left[h(\nabla f_\gamma(x))\right]\partial_\beta^{|\beta|}\varphi(x)\,dx\\
&=&\int_{\mathbb{R}^{n}}\int_{\mathbb{R}^{n}} h(y)g_x(y-\nabla f(x))\,dy\,\partial_\beta^{|\beta|}\varphi(x)\,dx\\
&=&(-1)^{|\beta|}\int_{\mathbb{R}^{n}}\int_{\mathbb{R}^{n}} h(y)\partial_\beta^{|\beta|}\big(g_x(y-\nabla f(x))\big)\,dy\,\varphi(x)\,dx.
\end{eqnarray*}
Thus
\[
    \int_{\mathbb{R}^{n}} h(y)\partial_\beta^{|\beta|}\big(g_x(y-\nabla f(x))\big)\,dy
\]
is a weak derivative $\partial_\beta^{|\beta|}k$ of $k$ on any bounded open set.  For compact sets $K$, we obtain
\begin{eqnarray*}
&&\int_K \left|\int_{\mathbb{R}^{n}} h(y)\partial_\beta^{|\beta|}\big(g_x(y-\nabla f(x))\big)\,dy\right|^p dx\\
&\leq& \|h\|_\infty^p\lambda^n(K)
\left(\sup_{x\in\mathbb{R}^{n}}\int_{\mathbb{R}^{n}}\left|\partial_\beta^{|\beta|}\big(g_x(y-\nabla f(x))\big)\right|dy\right)^p<\infty
\end{eqnarray*}
for all $p\geq2$ because of our assumptions on $g$ and $f$ and substitution, where $\lambda^n$ denotes Lebesgue measure.  It follows from Sobolev embeddings with respect to H\"older spaces that for all bounded and open sets $\Omega$ there exists a version $\widehat{k}$ of $k$ such that $\widehat{k}\in C^7(\Omega)$.  The latter version can be extended to $\Omega=\mathbb{R}^n$, and we also denote it by $\widehat{k}$.  Since $\partial_\beta^{|\beta|}k$ is bounded for $|\beta|\leq8$, we conclude that $\widehat{k}\in C_b^7(\mathbb{R}^n)$.
\end{proof}

\begin{lemma}[Derivative bounds for covariance square roots]
\label{app:lem:sqrt_derivative_bounds}
Assuming that for all compact sets $K$
\[
    \sup_{x\in K}|g(x,\cdot)|\in L^1(\mathbb{R}^n),
\]
and assuming positivity of the density functions, we have for $m=1,\dots,7$ that
\begin{equation}
    \left\Vert \partial_{j_1}\cdots \partial_{j_m} A^{1/2}(x) \right\Vert \leq C l_m(x),
    \label{app:eq:sqrt_derivative_bound}
\end{equation}
where the function $l_m(x)$ is defined as
\begin{eqnarray}
    l_m(x) &:=& \sum_{r=0}^{m-1} \left( \frac{1}{m(x) + s(x)(n-1)^{1/2}} \left( 1 + \frac{2 s(x)(n-1)^{1/2}}{m(x) - s(x)(n-1)^{-1/2}} \right) \right)^{-(r+1/2)} \nonumber \\
    && \times \max_{|\beta|\leq m} \left\Vert \partial_\beta^{|\beta|} A(x) \right\Vert^{r+1}. \label{app:eq:sqrt_derivative_lm}
\end{eqnarray}
Here $m(x)=\tr(A(x))/n$ and
\[
    s^2(x)=n^{-1}\left(\tr(A(x)^2)-\frac{\tr(A(x))^2}{n}\right).
\]
\end{lemma}

\begin{proof}
To prove this, we need the fact that the Fr\'echet derivatives of the square-root function $\varphi(A)=A^{1/2}$ can be represented as follows; see Theorem~1.1 in \citet{MN}:
\[
    \nabla \varphi(A)[H]=\int_0^\infty e^{-t\varphi(A)} H e^{-t\varphi(A)}\,dt,
\]
and higher derivatives of order $m\geq2$ are given by
\begin{eqnarray}
\nabla^m \varphi(A)[H,\dots,H]
&=&-\nabla\varphi(A)\left[\sum_{p+q=m-2}\frac{m!}{(p+1)!(q+1)!}\big(\nabla^{p+1}\varphi(A)[H,\dots,H]\big)\right.\nonumber\\
&&\left.\times \big(\nabla^{q+1}\varphi(A)[H,\dots,H]\big)\right]
\label{app:eq:sqrt_frechet_recursion}
\end{eqnarray}
for all $A\in\mathbb{S}$ and symmetric $n\times n$ matrices $H$.  Moreover, we have the following estimate for $m\geq0$:
\begin{equation}
    \left\Vert \nabla^{m+1}\varphi(A) \right\Vert
    \leq (\sqrt n)^m (m+1)! C_m 2^{-2(m+1)}\lambda_{\min}(A)^{-(m+1/2)},
    \label{app:eq:sqrt_derivative_estimate}
\end{equation}
where $\lambda_{\min}(A)>0$ is the smallest eigenvalue of $A$ and $C_m:=\frac{1}{m+1}\binom{2m}{m}$.

We find that $\partial_l A^{1/2}(x)=\nabla\varphi(A(x))[\partial_l A(x)]$ and
\[
    \partial_j\partial_l A^{1/2}(x)
    =\nabla^2\varphi(A(x))[\partial_j A(x),\partial_l A(x)]
    +\nabla\varphi(A(x))[\partial_j\partial_l A(x)].
\]
Thus, it follows from Eq.~\eqref{app:eq:sqrt_derivative_estimate} that
\[
    \left\Vert\partial_l A^{1/2}(x)\right\Vert
    \leq C\lambda_{\min}(A(x))^{-1/2}\left\Vert\partial_l A(x)\right\Vert,
\]
and
\begin{eqnarray*}
\left\Vert\partial_j\partial_l A^{1/2}(x)\right\Vert
&\leq& C_1\lambda_{\min}(A(x))^{-(1+1/2)}\left\Vert\partial_j A(x)\right\Vert\left\Vert\partial_l A(x)\right\Vert\\
&&+C_2\lambda_{\min}(A(x))^{-1/2}\left\Vert\partial_j\partial_l A(x)\right\Vert.
\end{eqnarray*}
More generally, for $m=1,\dots,7$,
\begin{eqnarray}
\left\Vert\partial_{j_1}\cdots\partial_{j_m} A^{1/2}(x)\right\Vert
&\leq& C_m \left\{\sum_{r=0}^{m-1}\lambda_{\min}(A(x))^{-(r+1/2)}\right.\nonumber\\
&&\left.\times \max_{|\beta|\leq m}\left\Vert\partial_\beta^{|\beta|}A(x)\right\Vert^{r+1}\right\}.
\label{app:eq:sqrt_partial_estimate}
\end{eqnarray}

Let us now provide a lower bound for $\lambda_{\min}(A(x))$ in terms of $\tr(A(x))$ and $\tr(A(x)^2)$. Define
\[
    s^2(x)=n^{-1}\left(\tr(A(x)^2)-\frac{\tr(A(x))^2}{n}\right),
    \qquad
    m(x)=\frac{\tr(A(x))}{n}.
\]
Then, from Corollary~2.1, Corollary~2.2, and Theorem~2.1 in \citet{WS}, we obtain
\begin{eqnarray*}
\frac{1}{\lambda_{\min}(A(x))}
&\leq& \frac{1}{\lambda_{\max}(A(x))}\left(1+\frac{2s(x)(n-1)^{1/2}}{m(x)-s(x)(n-1)^{-1/2}}\right)\\
&\leq& \frac{1}{m(x)+s(x)(n-1)^{1/2}}\left(1+\frac{2s(x)(n-1)^{1/2}}{m(x)-s(x)(n-1)^{-1/2}}\right).
\end{eqnarray*}
Therefore, from Eq.~\eqref{app:eq:sqrt_partial_estimate}, we obtain Eq.~\eqref{app:eq:sqrt_derivative_bound} with $l_m(x)$ defined in Eq.~\eqref{app:eq:sqrt_derivative_lm}.
\end{proof}

\section{One-Step Expansions for Small-Noise SDEs}
\label{app:sde_one_step_expansions}

The moment-matching criteria above require the moments of the SDE increment $\Delta=X_\eta-x$.  The optimizer SDEs in this thesis have the small-noise form
\begin{equation}
    \diff X_t=b(X_t)\,\diff t+
    \sqrt{\eta}\,\sigma(X_t)\,\diff W_t,
    \qquad X_0=x,
    \label{app:eq:basic_small_noise_sde_moments}
\end{equation}
where the time interval also has length $\eta$.  The next result is the main calculation used repeatedly in the thesis.

\begin{lemma}[One-step moments of a small-noise SDE]
\label{app:lem:small_noise_sde_moments}
Let $0<\eta<1$ and assume that Assumption~\ref{app:ass:regularity_f} holds for the underlying objective, and that $b$, $\sigma$, and enough of their derivatives belong to $\mathcal G$ so that the expansions below are justified.  Define $\Delta=X_\eta-x$ for the solution of \eqref{app:eq:basic_small_noise_sde_moments}, and write $a(x)=\sigma(x)\sigma(x)^\top$.  Then, for all coordinates $i,j$,
\begin{equation}
\begin{split}
    \E\Delta_i
    &=\eta b_i(x)
      +\frac{\eta^2}{2}\sum_{\ell=1}^d b_\ell(x)\partial_\ell b_i(x)
      +O(\eta^3).
\end{split}
\label{app:eq:sde_increment_first_moment}
\end{equation}
\begin{equation}
    \E[\Delta_i\Delta_j]
    =\eta^2\left(b_i(x)b_j(x)+a_{ij}(x)\right)+O(\eta^3).
\label{app:eq:sde_increment_second_moment}
\end{equation}
\begin{equation}
    \E\prod_{r=1}^s \Delta_{i_r}
    =O(\eta^3),
    \qquad s\ge3.
\label{app:eq:sde_increment_higher_moment}
\end{equation}
All $\bigO(\cdot)$ terms are in the polynomial-growth sense of \eqref{app:eq:polynomial_growth_big_o}.
\end{lemma}

\begin{proof}[Proof sketch]
Let $\mathcal L_\eta$ be the generator in \eqref{app:eq:small_noise_generator}.  For a smooth test function $g$,
\begin{equation}
    \E g(X_\eta)
    =g(x)+\eta\mathcal L_\eta g(x)
    +\frac{\eta^2}{2}\mathcal L_\eta^2g(x)
    +O(\eta^3).
    \label{app:eq:semigroup_expansion}
\end{equation}
For $g(y)=y_i-x_i$, this gives
\[
    \mathcal L_\eta g(x)=b_i(x), \qquad \mathcal L_\eta^2 g(x)=\mathcal L_\eta b_i(x) =\sum_\ell b_\ell(x)\partial_\ell b_i(x)+O(\eta),
\]
which proves \eqref{app:eq:sde_increment_first_moment}.  For $g(y)=(y_i-x_i)(y_j-x_j)$, the gradient vanishes at $x$ and the Hessian is constant, so $\mathcal L_\eta g(x)=\eta a_{ij}(x)$.  The second generator application contributes $2b_i(x)b_j(x)+O(\eta)$, giving \eqref{app:eq:sde_increment_second_moment}.  Higher moments follow from the fact that both the drift increment and the small-noise Brownian increment over a time interval of length $\eta$ are of size $\bigO(\eta)$ in $L^p$.
\end{proof}

The formulas show exactly what needs to be matched.  The drift $b$ controls the leading first moment, and the covariance $a=\sigma\sigma^\top$ controls the part of the leading second moment that is not already produced by the deterministic drift.

\section{Worked Derivation: SGD as a Stochastic Modified Equation}
\label{app:sgd_sde_derivation}

We now derive the standard SDE approximation of mini-batch SGD using the preceding moment formulas.  This repeats the intuition of Chapter~\ref{chap:background} in the formal notation used in the appendices.

mini-batch SGD is
\begin{equation}
    x_{k+1}=x_k-\eta\nabla f_{\gamma_k}(x_k),
    \label{app:eq:sgd_update_appendix}
\end{equation}
where
\[
    \E[\nabla f_\gamma(x)]=\nabla f(x), \qquad \Sigma(x)=\E\left[ (\nabla f_\gamma(x)-\nabla f(x)) (\nabla f_\gamma(x)-\nabla f(x))^\top \right].
\]
Started from $x$, the one-step increment is
\[
    \bar\Delta=-\eta\nabla f_\gamma(x).
\]
Its leading moments are
\begin{equation}
    \E\bar\Delta_i
    =-\eta\partial_i f(x).
\label{app:eq:sgd_discrete_first_moment}
\end{equation}
\begin{equation}
    \E[\bar\Delta_i\bar\Delta_j]
    =\eta^2\left(
        \partial_i f(x)\partial_j f(x)+\Sigma_{ij}(x)
    \right).
\label{app:eq:sgd_discrete_second_moment}
\end{equation}
Now consider the candidate small-noise SDE
\begin{equation}
    \diff X_t=b(X_t)\,\diff t+
    \sqrt{\eta}\,\sigma(X_t)\,\diff W_t,
    \qquad X_0=x.
    \label{app:eq:sgd_candidate_sde}
\end{equation}
By Lemma~\ref{app:lem:small_noise_sde_moments}, its leading one-step moments over a time interval of length $\eta$ are
\begin{align}
    \E\Delta_i&=\eta b_i(x)+O(\eta^2),\\
    \E[\Delta_i\Delta_j]
    &=\eta^2\left(b_i(x)b_j(x)+[\sigma(x)\sigma(x)^\top]_{ij}\right)+O(\eta^3).
\end{align}
Matching \eqref{app:eq:sgd_discrete_first_moment} and \eqref{app:eq:sgd_discrete_second_moment} gives
\[
    b(x)=-\nabla f(x), \qquad \sigma(x)\sigma(x)^\top=\Sigma(x).
\]
Thus the first-order stochastic modified equation for SGD is
\begin{equation}
    \boxed{
    \diff X_t=-\nabla f(X_t)\,\diff t+
    \sqrt{\eta}\,\Sigma(X_t)^{1/2}\,\diff W_t.
    }
    \label{app:eq:first_order_sgd_sde}
\end{equation}
Under the regularity assumptions of the weak approximation theorem, this SDE is a first-order weak approximation of SGD on every fixed time interval.

The second-order SME for vanilla SGD includes a finite-step drift correction.  Consider
\begin{equation}
    b(x)=-\nabla f(x)+\eta b_1(x),
    \qquad
    \sigma(x)\sigma(x)^\top=\Sigma(x).
\end{equation}
The SDE first moment from Lemma~\ref{app:lem:small_noise_sde_moments} is
\begin{align}
    \E\Delta_i
    &=-\eta\partial_i f(x)
      +\eta^2 b_{1,i}(x)
      +\frac{\eta^2}{2}
        \sum_{\ell=1}^d
        \partial_\ell f(x)\partial_{\ell i}^2 f(x)
      +O(\eta^3) \\
    &=-\eta\partial_i f(x)
      +\eta^2 b_{1,i}(x)
      +\frac{\eta^2}{4}\partial_i\norm{\nabla f(x)}^2
      +O(\eta^3).
\end{align}
Since the discrete first moment \eqref{app:eq:sgd_discrete_first_moment} has no $\eta^2$ term, choosing
\begin{equation}
    b_1(x)=-\frac14\nabla\norm{\nabla f(x)}^2
\end{equation}
cancels the finite-step bias.  This yields the classical second-order SME
\begin{equation}
    \boxed{
    \diff X_t=-\nabla\!\left(f(X_t)+\frac{\eta}{4}\norm{\nabla f(X_t)}^2\right)\diff t
    +\sqrt{\eta}\,\Sigma(X_t)^{1/2}\,\diff W_t.
    }
    \label{app:eq:second_order_sgd_sde}
\end{equation}
The formula is the version derived in \citet{li2017stochastic,li2019stochastic} under the regularity assumptions required for second-order weak approximation.

\begin{remark}[Why Gaussian Brownian noise can model non-Gaussian mini-batch noise]
The one-step mini-batch noise need not be Gaussian.  Weak approximation does not require a pathwise coupling between the Brownian motion and the sampled mini-batches.  It only requires that the moments appearing in the Taylor expansion of test functions match to the required order.  Therefore Brownian noise can reproduce the finite-time weak effect of a non-Gaussian stochastic-gradient increment when the relevant moments agree.  This is one of the main advantages of the weak framework.
\end{remark}

\section{A Practical Checklist for Optimizer SDE Derivations}
\label{app:sde_derivation_checklist}

Most SDE derivations in the thesis follow the same pattern.
\begin{enumerate}[leftmargin=*]
    \item \textbf{Choose the state.}  Include all variables needed to make the update Markovian: parameters, momentum, adaptive second moments, client states, clipping states, or other auxiliary variables.
    \item \textbf{Write the one-step increment.}  Express the algorithm as
    \[
        u_{k+1}=u_k+\bar\Delta(u_k,\xi_k,\eta),
    \]
    where $\xi_k$ contains all randomness at step $k$.
    \item \textbf{Compute conditional moments.}  Compute $\E[\bar\Delta\mid u_k=u]$ and $\E[\bar\Delta\bar\Delta^\top\mid u_k=u]$ to the order needed in $\eta$. If a higher-order SME is desired, compute higher products of components as well.
    \item \textbf{Compare with the SDE moments.}  Use Lemma~\ref{app:lem:small_noise_sde_moments} to identify the drift and diffusion covariance of the candidate SDE.
    \item \textbf{Check well-posedness or impose assumptions.}  State the smoothness, growth, and moment assumptions under which the SDE solution exists and the weak approximation theorem applies.
    \item \textbf{Analyze observables.}  Apply It\^o's Lemma or the generator to the loss, squared distance, Hamiltonian, stationary covariance, or any other quantity of interest.
\end{enumerate}

The weak approximation theorem guarantees finite-time agreement of smooth observables under its assumptions.  It does not automatically guarantee pathwise closeness, exact long-time stationary behavior, or preservation of every discrete-time stability threshold.  Those limitations are part of the motivation for the stability-corrected SDE constructions developed later in the thesis.

\chapter{Appendix for Chapter~\ref{chap:sam}: SAM}
\label{app:sam}


\section{Theoretical Framework - SDEs}\label{sam:sec:theor}

The weak-approximation machinery used in this appendix is centralized in Appendix~\ref{app:weak_approximation_framework}: the polynomial-growth $\bigO(\eta^p)$ convention is stated in Eq.~\ref{app:eq:polynomial_growth_big_o}, the one-step moment expansion for small-noise SDEs is Lemma~\ref{app:lem:small_noise_sde_moments}, and the local-to-global weak-approximation theorem is Theorem~\ref{app:thm:milstein_moment_matching}.

For reference, the order-1 weak approximation SDE of SGD is
\begin{equation} \label{sam:eq:SGD_Equation_Insights}
  dX_t = -\nabla f(X_t) d t + \sqrt{\eta}\left( \Sigma^{\text{SGD}}(X_t)\right)^{\frac{1}{2}}dW_t,
\end{equation}
where $\Sigma^{\text{SGD}}(x)$ is the mini-batch covariance
\begin{equation}\label{sam:eq:SGD_Covariance_Insights}
    \mathbb{E}\left[\left(\nabla f \left(x\right)-\nabla f_{\gamma}\left(x\right)\right)\left(\nabla f \left(x\right)-\nabla f_{\gamma}\left(x \right)\right)^T\right].
\end{equation}

\subsection{Formal Derivation - USAM} \label{sam:sec:formal_USAM}

The next result is inspired by \citet[Theorem~1]{li2017stochastic} and is derived under the regularity Assumption~\ref{app:ass:regularity_f}. We will consider the stochastic process $ X_t \in \mathbb{R}^d $ defined by
\begin{equation}\label{sam:eq:USAM_SDE}
dX_t = -\nabla \Tilde{f}^{\text{USAM}}(X_t) d t + \sqrt{\eta}\left( \Sigma^{\text{SGD}}(X_t)+ \rho \left( \tilde{\Sigma}(X_t) + \tilde{\Sigma}(X_t) ^{\top} \right) \right)^{\frac{1}{2}}dW_t
\end{equation}
where $$\Sigma^{\text{SGD}}(x):=\mathbb{E}\left[\left(\nabla f \left(x\right)-\nabla f_{\gamma}\left(x\right)\right)\left(\nabla f \left(x\right)-\nabla f_{\gamma}\left(x \right)\right)^T\right].
$$
is the usual covariance of SGD, while

\begin{equation} \label{sam:eq:USAM_sigma_star}
\tilde{\Sigma}(x) :=\mathbb{E} \left[ \left( \nabla f\left(x\right) - \nabla f_{\gamma}\left(x\right) \right)\left(\mathbb{E} \left[ \nabla^2 f_{\gamma}(x) \nabla f_{\gamma}(x)\right] - \nabla^2 f_{\gamma}(x) \nabla f_{\gamma}(x) \right)^{\top} \right]
\end{equation}
and $$\Tilde{f}^{\text{USAM}}(x):= f(x) + \frac{\rho}{2} \mathbb{E} \left[ \lVert \nabla f_{\gamma}(x) \rVert^2_2\right].$$

In the following, we will use the notation

\begin{equation}\label{sam:eq:USAM_Covariance}
\Sigma^{\text{USAM}}(x):= \left( \Sigma^{\text{SGD}}(X_t)+ \rho \left( \tilde{\Sigma}(X_t) + \tilde{\Sigma}(X_t) ^{\top} \right) \right)
\end{equation}

\begin{mybox}{gray}
\begin{theorem}[Stochastic modified equations] \label{sam:thm:USAM_SDE}
Let $0<\eta<1, T>0$ and set $N=\lfloor T / \eta\rfloor$. Let $ x_k \in \mathbb{R}^d, 0 \leq k \leq N$ denote a sequence of USAM iterations defined by Eq.~\ref{sam:eq:USAM_Discr_Update}. Additionally, let us take
\begin{equation}\label{sam:eq:USAM_rho_theta_half}
\rho = \mathcal{O}\left(\eta^{\frac{1}{2}}\right).
\end{equation}

Consider the stochastic process $X_t$ defined in Eq.~\ref{sam:eq:USAM_SDE} and fix some test function $g \in G$ and suppose that $g$ and its partial derivatives up to order 6 belong to $G$.

Then, under Assumption~\ref{app:ass:regularity_f}, there exists a constant $ C>0 $ independent of $ \eta $ such that for all $ k=0,1, \ldots, N $, we have

$$
\left|\mathbb{E} g\left(X_{k \eta}\right)-\mathbb{E} g\left(x_k\right)\right| \leq C \eta^1 .
$$

That is, the SDE \eqref{sam:eq:USAM_SDE} is an order $ 1 $ weak approximation of the USAM iterations \eqref{sam:eq:USAM_Discr_Update}.
\end{theorem}
\end{mybox}

\begin{mybox}{gray}
\begin{lemma} \label{sam:lemma:USAM_SDE}
Under the assumptions of Theorem~\ref{sam:thm:USAM_SDE}, let $ 0<\eta<1 $ and consider $ x_k, k \geq 0 $ satisfying the USAM iterations \eqref{sam:eq:USAM_Discr_Update}
$$
x_{k+1}=x_k-\eta \nabla f_{\gamma_k}\left(x_k + \rho \nabla f_{\gamma_k}(x_k) \right)
$$
with $ x_0=x \in \mathbb{R}^d $. Additionally, we define $\partial_{e_i} \Tilde{f}^{\text{USAM}}(x) := \partial_{e_i} f(x) + \rho \mathbb{E} \left[ \sum_j \partial_{e_i+e_j}^{2} f_{\gamma}(x) \partial_{e_j}f_{\gamma}(x)\right]$. From the definition the one-step difference $ \bar{\Delta}=x_1-x $, then we have

\begin{enumerate}
\item $ \mathbb{E} \bar{\Delta}_{i}=-\partial_{e_i} \Tilde{f}^{\text{USAM}}(x) \eta +\mathcal{O}(\eta \rho^2) \quad \forall i = 1, \ldots,d$.
\item $ \mathbb{E} \bar{\Delta}_{i} \bar{\Delta}_{j}=\partial_{e_i} \Tilde{f}^{\text{USAM}}(x) \partial_{e_j} \Tilde{f}^{\text{USAM}}(x) \eta^2 + \Sigma^{\text{USAM}}_{(i j)} \eta^2 + \mathcal{O}\left(\eta^3 \right)\quad \forall i,j = 1, \ldots,d$.
\item $\mathbb{E} \prod_{j=1}^s \Bar{\Delta}_{i_j} =\mathcal{O}\left(\eta^3\right) \quad \forall s \geq 3, \quad i_j \in \{ 1, \ldots, d\}.$
\end{enumerate}
and all the functions above are evaluated at $ x $.
\end{lemma}
\end{mybox}

Together with many other proofs in this Section, the following one relies on a Taylor expansion. The truncated terms are multiplied by a mixture of terms in $\eta$ and $\rho$. Therefore, a careful balancing of the relative size of these two quantities is needed as reflected in Equation~\ref{sam:eq:USAM_rho_theta_half}.

\begin{proof}[Proof of Lemma~\ref{sam:lemma:USAM_SDE}]
Since the first step is to evaluate $\mathbb{E} \Delta_{i} = \mathbb{E} \left[ - \partial_{e_i} f_{\gamma}(x+ \rho \nabla f_{\gamma}(x)) \eta \right]$, we start by analyzing $\partial_{e_i} f_{\gamma}(x+ \rho \nabla f_{\gamma}(x))$, that is the partial derivative in the direction $e_i:=(0, \cdots, 0, \underset{i-th}{1}, 0, \cdots,0)$. Then, we have that

\begin{equation}
\partial_{e_i} f_{\gamma}(x+ \rho \nabla f_{\gamma}(x)) = \partial_{e_i} f_{\gamma}(x) + \sum_{\vert \alpha \vert=1}\partial_{e_i+\alpha}^{2} f_{\gamma}(x) \rho \partial_{\alpha}f_{\gamma}(x) + \mathcal{R}^{\partial_{e_i} f_{\gamma}(x)}_{x,1}(\rho \nabla f_{\gamma}(x)),
\end{equation}
where the residual is defined in \citet[Eq.~(4)]{folland2005higher}. Therefore, for some constant $c\in (0,1)$, it holds that

\begin{equation}
\mathcal{R}^{\partial_{e_i} f_{\gamma}(x)}_{x,1}(\rho \nabla f_{\gamma}(x)) = \sum_{\vert \alpha \vert=2} \frac{\partial_{e_i+\alpha}^{3} f_{\gamma}(x + c \rho \nabla f_{\gamma}(x)) \rho^{2} \left( \nabla f_{\gamma}(x) \right)^{\alpha}}{\alpha !}.
\end{equation}
Therefore, we can rewrite it as

\begin{align} \label{sam:eq:USAM_Estim_Rewritten}
\partial_{e_i} f_{\gamma}(x+ \rho \nabla f_{\gamma}(x)) = \partial_{e_i} f_{\gamma}(x) + \rho\sum_j \partial_{e_i+e_j}^{2} f_{\gamma}(x) \partial_{e_j}f_{\gamma}(x)+ \rho^2 \left[ \sum_{\vert \alpha \vert=2} \frac{\partial_{e_i+\alpha}^{3} f_{\gamma}(x + c \rho \nabla f_{\gamma}(x))\left( \nabla f_{\gamma}(x) \right)^{\alpha}}{\alpha !} \right]
\end{align}
Now, we observe that
\begin{equation}
K_{i}(x) := \left[ \sum_{\vert \alpha \vert=2} \frac{\partial_{e_i+\alpha}^{3} f_{\gamma}(x + c \rho \nabla f_{\gamma}(x))\left( \nabla f_{\gamma}(x) \right)^{\alpha}}{\alpha !} \right]
\end{equation}
is a finite sum of products of functions that by assumption are in $G$. Therefore, $K_{i}(x) \in G$ and$\Bar{K}_{i}(x) = \mathbb{E} \left[ K_{i}(x) \right] \in G$. Based on these definitions, we rewrite Eq.~\ref{sam:eq:USAM_Estim_Rewritten} as
\begin{equation} \label{sam:eq:USAM_Estim_Rewritten_1}
\partial_{e_i} f_{\gamma}(x+ \rho \nabla f_{\gamma}(x)) = \partial_{e_i} f_{\gamma}(x) + \rho\sum_j \partial_{e_i+e_j}^{2} f_{\gamma}(x) \partial_{e_j}f_{\gamma}(x) + \rho^2 K_{i}(x).
\end{equation}
which implies that

\begin{equation} \label{sam:eq:USAM_Estim_Rewritten_2}
\mathbb{E} \left[ \partial_{e_i} f_{\gamma}(x+ \rho \nabla f_{\gamma}(x)) \right] = \partial_{e_i} f(x) + \rho \mathbb{E} \left[ \sum_j \partial_{e_i+e_j}^{2} f_{\gamma}(x) \partial_{e_j}f_{\gamma}(x)\right] + \rho^2 \Bar{K}_{i}(x).
\end{equation}
Let us now remember that

\begin{equation} \label{sam:eq:USAM_Real_Rewritten}
\partial_{e_i} \Tilde{f}^{\text{USAM}}(x)=\partial_{e_i} \left( f(x) + \frac{\rho}{2} \mathbb{E} \left[ \lVert \nabla f_{\gamma}(x) \rVert_2^2 \right] \right) = \partial_{e_i} f(x) + \rho\mathbb{E} \left[ \sum_j \partial_{e_i+e_j}^{2} f_{\gamma}(x) \partial_{e_j}f_{\gamma}(x) \right] 
\end{equation}

Therefore, by using Eq.~\ref{sam:eq:USAM_Estim_Rewritten_2}, Eq.~\ref{sam:eq:USAM_Real_Rewritten}, and the assumption \eqref{sam:eq:USAM_rho_theta_half} we have that $\forall i = 1, \ldots,d$

\begin{equation} \label{sam:eq:USAM_Estim_Rewritten_3}
\mathbb{E} \bar{\Delta}_{i} = -\partial_{e_i} \Tilde{f}^{\text{USAM}}(x) \eta + \eta \rho^2 \Bar{K}_{i}(x) = -\partial_{e_i} \Tilde{f}^{\text{USAM}}(x) \eta + \mathcal{O}\left(\eta^2 \right).
\end{equation}
Additionally, we have that

\begin{align}
 \mathbb{E} \bar{\Delta}_{i} \bar{\Delta}_{j} = & \text{Cov}(\bar{\Delta}_{i}, \bar{\Delta}_{j}) + \mathbb{E} \bar{\Delta}_{i} \mathbb{E}\bar{\Delta}_{j}  \nonumber \\
 & \overset{\eqref{sam:eq:USAM_Estim_Rewritten_3}}{=} \text{Cov}(\bar{\Delta}_{i}, \bar{\Delta}_{j}) + \partial_{e_i} \Tilde{f}^{\text{USAM}} \partial_{e_j} \Tilde{f}^{\text{USAM}} \eta^2+ \eta^2 \rho^2 ( \partial_{e_i} \Tilde{f}^{\text{USAM}} \Bar{K}_{j}(x) + \partial_{e_j} \Tilde{f}^{\text{USAM}} \Bar{K}_{i}(x)) \nonumber \\
 & + \eta^2 \rho^4 \Bar{K}_{i}(x) \Bar{K}_{j}(x) \nonumber \\
 & = \text{Cov}(\bar{\Delta}_{i}, \bar{\Delta}_{j}) + \partial_{e_i} \Tilde{f}^{\text{USAM}} \partial_{e_j} \Tilde{f}^{\text{USAM}} \eta^2 + \mathcal{O}\left(\eta^2 \rho^2 \right) + \mathcal{O}\left(\eta^2 \rho^4 \right) \nonumber \\
 & =\partial_{e_i} \Tilde{f}^{\text{USAM}} \partial_{e_j} \Tilde{f}^{\text{USAM}} \eta^2+\text{Cov}(\bar{\Delta}_{i}, \bar{\Delta}_{j}) + \mathcal{O}\left(\eta^2 \rho^2 \right) + \mathcal{O}\left(\eta^2 \rho^4 \right)\quad \forall i,j = 1, \ldots,d \label{sam:eq:USAM_Cov_final_step}
\end{align}
Let us now recall the expression \eqref{sam:eq:USAM_sigma_star} of $\tilde{\Sigma}$ and the expression \eqref{sam:eq:USAM_Covariance} of $\Sigma^{\text{USAM}}$. Then, we automatically have that

\begin{equation}
 \text{Cov}(\bar{\Delta}_{i}, \bar{\Delta}_{j}) =\eta^2 \left( \Sigma^{\text{SGD}}_{i,j}(x) + \rho \left[ \tilde{\Sigma}_{i,j}(x)+ \tilde{\Sigma}_{i,j}(x)^{\top} \right] + \mathcal{O}(\rho^2) \right) = \eta^2 \Sigma^{\text{USAM}}_{i,j}(x) +\mathcal{O}(\eta^2 \rho^2)
\end{equation}
Therefore, remembering Eq.~\ref{sam:eq:USAM_Cov_final_step} and Eq.~\ref{sam:eq:USAM_rho_theta_half} we have

\begin{equation}
\mathbb{E} \bar{\Delta}_{i} \bar{\Delta}_{j} =\partial_{e_i} \Tilde{f}^{\text{USAM}} \partial_{e_j} \Tilde{f}^{\text{USAM}} \eta^2+ \Sigma^{\text{USAM}}_{i,j} \eta^2 + \mathcal{O}\left(\eta^3 \right), \quad \forall i,j = 1, \ldots,d
\end{equation}
Finally, with analogous considerations, it is obvious that under our assumptions

$$
\mathbb{E} \prod_{j=1}^s \bar{\Delta}_{i_j}= \mathcal{O}\left(\eta^s\right) \quad \forall s \geq 3, \quad i_j \in \{1, \ldots, d\}
$$
which in particular implies that
$$
\mathbb{E} \prod_{j=1}^3 \bar{\Delta}_{i_j}= \mathcal{O}\left(\eta^3\right), \quad i_j \in \{1, \ldots, d\}.
$$

\end{proof}

\paragraph{Additional Insights from Lemma~\ref{sam:lemma:USAM_SDE}.} Let us notice that $\nabla f_{\gamma}(x)$ is dominated by a factor $M(1 + \vert x \vert)$, if all $\partial_{e_i+\alpha}^{3} f_{\gamma}(x)$ are limited by a common constant $L$, for some positive constant $C$ we have that

\begin{align}
\left| K_{i}(x) \right| = & \rho^2\left| \sum_{\vert \alpha \vert=2} \frac{\partial_{e_i+\alpha}^{3} f_{\gamma}(x + c \rho \nabla f_{\gamma}(x))\left( \nabla f_{\gamma}(x) \right)^{\alpha}}{\alpha !} \right| \\
 & \leq \rho^2 C L \lVert \nabla f_{\gamma}(x) \nabla f_{\gamma}(x)^{\top} \rVert_{F}^2 \leq \rho^2 C L d^2M^2(1 + \lvert x\rvert)^2
\end{align}
Therefore, $K_{i}(x)$ does not only lay in $G$, but has at most quadratic growth. \\

\begin{proof}[Proof of Theorem~\ref{sam:thm:USAM_SDE}] 
\label{sam:proof:USAM_SDE}
To prove this result, all we need to do is check the conditions in Theorem~\ref{app:thm:milstein_moment_matching}. As we apply Lemma~\ref{app:lem:small_noise_sde_moments}, we make the following choices:

\begin{itemize}
\item $b(x)=-\nabla \Tilde{f}^{\text{USAM}}\left(x\right)$;
\item $\sigma(x) =\Sigma^{\text{USAM}}(x)^{\frac{1}{2}}$.
\end{itemize}
First of all, we notice that $\forall i = 1, \ldots, d$, it holds that

\begin{itemize}
\item $\mathbb{E} \bar{\Delta}_{i} \overset{\text{1. Lemma~\ref{sam:lemma:USAM_SDE}}}{=}-\partial_{e_i} \Tilde{f}^{\text{USAM}}(x)\eta+ \mathcal{O}(\eta^2)$;
\item $ \mathbb{E} \Delta_{i} \overset{\text{1. Lemma~\ref{app:lem:small_noise_sde_moments}}}{=} -\partial_{e_i} \Tilde{f}^{\text{USAM}}(x)\eta +\mathcal{O}\left(\eta^2\right)$.
\end{itemize}
Therefore, we have that for some $K_1(x) \in G$

\begin{equation}\label{sam:eq:USAM_cond1}
\left|\mathbb{E} \Delta_{i}-\mathbb{E} \bar{\Delta}_{i}\right| \leq K_1(x) \eta^{2}, \quad \forall i = 1, \ldots,d.
\end{equation}
Additionally, we notice that $\forall i,j = 1, \ldots, d$, it holds that

\begin{itemize}
\item $ \mathbb{E} \bar{\Delta}_{i} \bar{\Delta}_{j} \overset{\text{2. Lemma~\ref{sam:lemma:USAM_SDE}}}{=}\partial_{e_i} \Tilde{f}^{\text{USAM}} \partial_{e_j} \Tilde{f}^{\text{USAM}} \eta^2+ \Sigma^{\text{USAM}}_{i,j} \eta^2 + \mathcal{O}\left(\eta^3 \right)$;
\item $ \mathbb{E} \Delta_{i} \Delta_{j} \overset{\text{2. Lemma~\ref{app:lem:small_noise_sde_moments}}}{=}\partial_{e_i} \Tilde{f}^{\text{USAM}} \partial_{e_j} \Tilde{f}^{\text{USAM}} \eta^2+ \Sigma^{\text{USAM}}_{i,j} \eta^2 + \mathcal{O}\left(\eta^3 \right)$.
\end{itemize}
Therefore, we have that for some $K_2(x) \in G$

\begin{equation}\label{sam:eq:USAM_cond2}
\left|\mathbb{E} \Delta_{i} \Delta_{j} - \mathbb{E} \bar{\Delta}_{i} \bar{\Delta}_{j}\right| \leq K_2(x) \eta^{2}, \quad \forall i,j = 1, \ldots, d
\end{equation}
Additionally, we notice that $\forall s \geq 3, \forall i_j \in \{1, \ldots, d \}$, it holds that

\begin{itemize}
\item $ \mathbb{E} \prod_{j=1}^s \bar{\Delta}_{i_j}\overset{\text{3. Lemma~\ref{sam:lemma:USAM_SDE}}}{=}\mathcal{O}\left(\eta^3\right)$;
\item $ \mathbb{E} \prod_{j=1}^s \Delta_{i_j}\overset{\text{3. Lemma~\ref{app:lem:small_noise_sde_moments}}}{=}\mathcal{O}\left(\eta^3\right)$.
\end{itemize}
Therefore, we have that for some $K_3(x) \in G$

\begin{equation}\label{sam:eq:USAM_cond3}
\left|\mathbb{E} \prod_{j=1}^s \Delta_{i_j}-\mathbb{E} \prod_{j=1}^s \bar{\Delta}_{i_j}\right| \leq K_3(x) \eta^{2}.
\end{equation}
Additionally, for some $K_4(x) \in G$, $\forall i_j \in \{1, \ldots, d \}$

\begin{equation} \label{sam:eq:USAM_cond4}
\mathbb{E} \prod_{j=1}^{ 3}\left|\bar{\Delta}_{\left(i_j\right)}\right| \overset{\text{3. Lemma~\ref{sam:lemma:USAM_SDE}}}{\leq}K_4(x) \eta^{2}.
\end{equation}
Finally, Eq.~\ref{sam:eq:USAM_cond1}, Eq.~\ref{sam:eq:USAM_cond2}, Eq.~\ref{sam:eq:USAM_cond3}, and Eq.~\ref{sam:eq:USAM_cond4} allow us to conclude the proof.

\end{proof}

\begin{mybox}{gray}
\begin{corollary}\label{sam:thm:USAM_SDE_Simplified}
Let us take the same assumptions as Theorem~\ref{sam:thm:USAM_SDE}. Additionally, let us assume that the dynamics is near the minimizer. In this case, the noise structure is such that the stochastic gradient can be written as $\nabla f_{\gamma}(x) = \nabla f(x) + Z$ such that $Z$ is the noise that does not depend on $x$. Therefore, the SDE \eqref{sam:eq:USAM_SDE} becomes

\begin{equation}\label{sam:eq:USAM_SDE_Simplified}
dX_t = -\nabla \Tilde{f}^{\text{USAM}}(X_t) d t + \left( I_d + \rho \nabla^2 f(X_t) \right) \left( \eta \Sigma^{\text{SGD}}(X_t)\right)^{\frac{1}{2}} dW_t
\end{equation}
where $$\Sigma^{\text{SGD}}(x):=\mathbb{E}\left[\left(\nabla f \left(x\right)-\nabla f_{\gamma}\left(x\right)\right)\left(\nabla f \left(x\right)-\nabla f_{\gamma}\left(x \right)\right)^T\right]
$$
is the usual covariance of SGD, and $$\Tilde{f}^{\text{USAM}}(x) = f(x) + \frac{\rho}{2} \lVert \nabla f(x) \rVert^2_2.$$
\end{corollary}
\end{mybox}

\begin{proof}[Proof of Corollary~\ref{sam:thm:USAM_SDE_Simplified}]
Based on our assumption on the noise structure, we can rewrite Eq.~\ref{sam:eq:USAM_sigma_star} of the matrix $\tilde{\Sigma}$ as

\begin{align}
\tilde{\Sigma}(x) & =\mathbb{E} \left[ \left( \nabla f\left(x\right) - \nabla f_{\gamma}\left(x\right) \right)\left(\mathbb{E} \left[ \nabla^2 f_{\gamma}(x) \nabla f_{\gamma}(x)\right] - \nabla^2 f_{\gamma}(x) \nabla f_{\gamma}(x) \right)^{\top} \right] \\
& = \nabla^2 f(x)\mathbb{E} \left[ \left( \nabla f\left(x\right) - \nabla f_{\gamma}\left(x\right) \right)\left(\nabla f(x) - \nabla f_{\gamma}(x) \right)^{\top} \right] 
\end{align}
Therefore, the Eq.~\ref{sam:eq:USAM_Covariance} of the covariance $\Sigma^{\text{USAM}}$ becomes

\begin{equation}
 \Sigma^{\text{USAM}}(x)= \left( I_d+ 2 \rho \nabla^2 f(x) \right)\Sigma^{\text{SGD}}(X_t)
\end{equation}
which implies that

\begin{equation}
 (\Sigma^{\text{USAM}}(x))^{\frac{1}{2}} \approx \left( I_d+ \rho \nabla^2 f(x) \right)(\Sigma^{\text{SGD}}(X_t))^{\frac{1}{2}}.
\end{equation}
Finally, we have that

\begin{align}
\Tilde{f}^{\text{USAM}}(x) & := f(x) + \frac{\rho}{2} \mathbb{E} \left[ \lVert \nabla f_{\gamma}(x) \rVert^2_2\right] =f(x) + \frac{\rho}{2} \mathbb{E} \left[ \lVert \nabla f(x) \rVert^2_2 + Z^2 + 2 Z \nabla f_{\gamma}(x)\right] \\
& = f(x) + \frac{\rho}{2} \lVert \nabla f(x) \rVert^2_2 + \frac{\rho}{2} \mathbb{E} \left[ Z^2 \right] 
\end{align}
Since the component $\mathbb{E} \left[ Z^2 \right] $ is independent on $x$, we ignore it and conclude that

$$
\Tilde{f}^{\text{USAM}}(x) = f(x) + \frac{\rho}{2} \lVert \nabla f(x) \rVert^2_2.
$$

\end{proof}

\subsubsection{USAM is SGD if \texorpdfstring{$\rho = \mathcal{O}(\eta)$}{Lg} }

The following result is inspired by \citet[Theorem~1]{li2017stochastic}.

\begin{mybox}{gray}
\begin{theorem}[Stochastic modified equations] \label{sam:thm:USAM_SGD}
Let $0<\eta<1, T>0$ and set $N=\lfloor T / \eta\rfloor$. Let $ x_k \in \mathbb{R}^d, 0 \leq k \leq N$ denote a sequence of USAM iterations defined by Eq.~\ref{sam:eq:USAM_Discr_Update}. Additionally, let us take

\begin{equation}\label{sam:eq:USAM_SGD_rho}
\rho = \mathcal{O}\left(\eta^{1}\right).
\end{equation}
Define $ X_t \in \mathbb{R}^d $ as the stochastic process satisfying the SDE

\begin{equation}\label{sam:eq:USAM_SGD_SDE}
d X_t=-\nabla f\left(X_t\right) d t+\left(\eta \Sigma^{\text{SGD}}\left(X_t\right)\right)^{1 / 2} d W_t
\end{equation}

Such that $X_0=x_0$ and $$\Sigma^{\text{SGD}}(x):=\mathbb{E}\left[\left(\nabla f \left(x\right)-\nabla f_{\gamma}\left(x\right)\right)\left(\nabla f \left(x\right)-\nabla f_{\gamma}\left(x \right)\right)^T\right]
$$

Fix some test function $g \in G$ and suppose that $g$ and its partial derivatives up to order 6 belong to $G$.

Then, under Assumption~\ref{app:ass:regularity_f}, there exists a constant $ C>0 $ independent of $ \eta $ such that for all $ k=0,1, \ldots, N $, we have

$$
\left|\mathbb{E} g\left(X_{k \eta}\right)-\mathbb{E} g\left(x_k\right)\right| \leq C \eta^1 .
$$

That is, the SDE \eqref{sam:eq:USAM_SGD_SDE} is an order $ 1 $ weak approximation of the USAM iterations \eqref{sam:eq:USAM_Discr_Update}.
\end{theorem}
\end{mybox}

\begin{mybox}{gray}
\begin{lemma}\label{sam:lemma:USAM_SGD}
Under the assumptions of Theorem~\ref{sam:thm:USAM_SGD}, let $ 0<\eta<1 $. Consider $ x_k, k \geq 0 $ satisfying the USAM iterations
$$
x_{k+1}=x_k-\eta \nabla f_{\gamma_k}\left(x_k + \rho \nabla f_{\gamma_k}(x_k) \right)
$$
with $ x_0=x \in \mathbb{R}^d $. From the definition the one-step difference $ \bar{\Delta}=x_1-x $, then we have

\begin{enumerate}
\item $ \mathbb{E} \bar{\Delta}_{i}=-\partial_{e_i}f(x)\eta+ \mathcal{O}(\eta^2) \quad \forall i = 1, \ldots,d$.
\item $ \mathbb{E} \bar{\Delta}_{i} \bar{\Delta}_{j}=\partial_{e_i} f \partial_{e_j} f \eta^2+\Sigma^{\text{SGD}}_{(i j)} \eta^2 + \mathcal{O}\left(\eta^3 \right)\quad \forall i,j = 1, \ldots,d$.
\item $\mathbb{E} \prod_{j=1}^s \bar{\Delta}_{i_j} =\mathcal{O}\left(\eta^3\right) \quad \forall s \geq 3, \quad i_j \in \{ 1, \ldots, d\}.$
\end{enumerate}
All functions above are evaluated at $ x $.
\end{lemma}
\end{mybox}

\begin{proof}[Proof of Lemma~\ref{sam:lemma:USAM_SGD}]
First of all, we write that

\begin{equation}\label{sam:eq:USAM_SGD_Estim}
 \partial_{e_i} f_{\gamma}(x+ \rho \nabla f_{\gamma}(x))= \partial_{e_i} f_{\gamma}(x) + \mathcal{R}^{\partial_{e_i} f_{\gamma}(x)}_{x,0}(\rho \nabla f_{\gamma}(x)),
\end{equation}
where the residual is defined in \citet[Eq.~(4)]{folland2005higher}. Therefore, for some constant $c\in (0,1)$, it holds that

\begin{equation}\label{sam:eq:USAM_SGD_Taylor}
\mathcal{R}^{\partial_{e_i} f_{\gamma}(x)}_{x,0}(\rho \nabla f_{\gamma}(x)) = \sum_{\vert \alpha \vert=1} \frac{\partial_{e_i+\alpha}^{2} f_{\gamma}(x + c \rho \nabla f_{\gamma}(x)) \rho^{1} \left( \nabla f_{\gamma}(x) \right)^{\alpha}}{\alpha !}.
\end{equation}
Let us now observe that $\mathcal{R}^{\partial_{e_i} f_{\gamma}(x)}_{x,0}(\rho \nabla f_{\gamma}(x))$ is a finite sum of products of functions in $G$ and that, therefore, it lies in $G$. Additionally, given its expression Eq.~\ref{sam:eq:USAM_SGD_Taylor}, we can factor out a common $\rho$ and have that $K(x) = \rho K_1(x)$ for some function $K_1(x) \in G$. Therefore, we rewrite Eq.~\ref{sam:eq:USAM_SGD_Estim} as

\begin{equation}\label{sam:eq:USAM_SGD_Estim_Rewritten}
\partial_{e_i} f_{\gamma}(x+ \rho \nabla f_{\gamma}(x)) = \partial_{e_i} f_{\gamma}(x) + \rho K_1(x).
\end{equation}
First of all, we notice that if we define $ \Bar{K}_1(x) = \mathbb{E} \left[ K_{1}(x) \right]$, also $\Bar{K}_1(x) \in G$. Therefore, it holds that
\begin{equation}\label{sam:eq:USAM_SGD_Estim_Rewritten_2}
\mathbb{E} \left[ \partial_{e_i} f_{\gamma}(x+ \rho \nabla f_{\gamma}(x)) \right] \overset{\eqref{sam:eq:USAM_SGD_Estim_Rewritten}}{=} \partial_{e_i} f(x) + \rho \Bar{K}_1(x)
\end{equation}
Therefore, using assumption \eqref{sam:eq:USAM_SGD_rho}, $\forall i = 1, \ldots,d$, we have that

\begin{equation}
\mathbb{E} \bar{\Delta}_{i} = -\partial_{e_i}f(x)\eta+ \eta \rho \Bar{K}_i(x)= -\partial_{e_i} f(x)\eta + \mathcal{O}\left(\eta^2\right)
\end{equation}
Additionally, by keeping in mind the definition of the covariance matrix $\Sigma$, We immediately have

\begin{align}
 \mathbb{E} \bar{\Delta}_{i} \bar{\Delta}_{j} \overset{\eqref{sam:eq:USAM_SGD_Estim_Rewritten}}{=} & Cov(\bar{\Delta}_{i}, \bar{\Delta}_{j}) + \mathbb{E} \bar{\Delta}_{i} \mathbb{E}\bar{\Delta}_{j} \nonumber \\
 & = \Sigma^{\text{SGD}}_{(i j)} \eta^2 + \partial_{e_i} f \partial_{e_j} f \eta^2+ \eta^2 \rho ( \partial_{e_i} f \Bar{K}_j(x) + \partial_{e_j} f \Bar{K}_i(x)) + \eta^2 \rho^2 \Bar{K}_i(x) \Bar{K}_j(x) \nonumber \\
 & = \Sigma^{\text{SGD}}_{(i j)} \eta^2 + \partial_{e_i} f \partial_{e_j} f \eta^2+ \mathcal{O}\left(\eta^2 \rho\right) + \mathcal{O}\left(\eta^2 \rho^2 \right) \nonumber \\
 & = \partial_{e_i} f \partial_{e_j} f \eta^2+\Sigma^{\text{SGD}}_{(i j)} \eta^2 + \mathcal{O}\left(\eta^3\right)\quad \forall i,j = 1, \ldots,d
\end{align}
Finally, with analogous considerations, it is obvious that under our assumptions

$$
\mathbb{E} \prod_{j=1}^s \bar{\Delta}_{i_j}= \mathcal{O}\left(\eta^3\right)\quad \forall s \geq 3, \quad i_j \in \{1, \ldots, d\}.
$$
\end{proof}

\begin{proof}[Proof of Theorem~\ref{sam:thm:USAM_SGD}] \label{sam:proof:USAM_SGD}
To prove this result, all we need to do is check the conditions in Theorem~\ref{app:thm:milstein_moment_matching}. As we apply Lemma~\ref{app:lem:small_noise_sde_moments}, we make the following choices:

\begin{itemize}
\item $b(x)=-\nabla f\left(x\right)$,
\item $\sigma(x) =\Sigma^{\text{SGD}}(X_t)^{\frac{1}{2}}$;
\end{itemize}
First of all, we notice that $\forall i = 1, \ldots, d$, it holds that

\begin{itemize}
\item $\mathbb{E} \bar{\Delta}_{i} \overset{\text{1. Lemma~\ref{sam:lemma:USAM_SGD}}}{=}-\partial_{e_i} f (x )\eta+\mathcal{O}\left(\eta^2\right)$;
\item $ \mathbb{E} \Delta_{i} \overset{\text{1. Lemma~\ref{app:lem:small_noise_sde_moments}}}{=}-\partial_{e_i} f (x )\eta+\mathcal{O}\left(\eta^2\right)$.
\end{itemize}
Therefore, we have that for some $K_1(x) \in G$

\begin{equation}\label{sam:eq:USAM_SGD_cond1}
\left|\mathbb{E} \Delta_{i}-\mathbb{E} \bar{\Delta}_{i}\right| \leq K_1(x) \eta^{2}, \quad \forall i = 1, \ldots, d.
\end{equation}
Additionally, we notice that $\forall i,j = 1, \ldots, d$, it holds that

\begin{itemize}
\item $ \mathbb{E} \bar{\Delta}_{i} \bar{\Delta}_{j} \overset{\text{2. Lemma~\ref{sam:lemma:USAM_SGD}}}{=}\partial_{e_i} f \partial_{e_j} f \eta^2+\Sigma^{\text{SGD}}_{(i j)} \eta^2 + \mathcal{O}\left(\eta^3\right)$;
\item $ \mathbb{E} \Delta_{i} \Delta_{j} \overset{\text{2. Lemma~\ref{app:lem:small_noise_sde_moments}}}{=}\partial_{e_i} f \partial_{e_j} f \eta^2+\Sigma^{\text{SGD}}_{(i j)} \eta^2 + \mathcal{O}\left(\eta^3\right)$.
\end{itemize}
Therefore, we have that for some $K_2(x) \in G$

\begin{equation}\label{sam:eq:USAM_SGD_cond2}
\left|\mathbb{E} \Delta_{i} \Delta_{j} - \mathbb{E} \bar{\Delta}_{i} \bar{\Delta}_{j}\right| \leq K_2(x) \eta^{2}, \quad \forall i,j = 1, \ldots, d
\end{equation}
Additionally, we notice that $\forall s \geq 3, \forall i_j \in \{1, \ldots, d \}$, it holds that

\begin{itemize}
\item $ \mathbb{E} \prod_{j=1}^s \bar{\Delta}_{i_j}\overset{\text{3. Lemma~\ref{sam:lemma:USAM_SGD}}}{=}\mathcal{O}\left(\eta^3\right)$;
\item $ \mathbb{E} \prod_{j=1}^s \Delta_{i_j}\overset{\text{3. Lemma~\ref{app:lem:small_noise_sde_moments}}}{=}\mathcal{O}\left(\eta^3\right)$.
\end{itemize}
Therefore, we have that for some $K_3(x) \in G$

\begin{equation}\label{sam:eq:USAM_SGD_cond3}
\left|\mathbb{E} \prod_{j=1}^s \Delta_{i_j}-\mathbb{E} \prod_{j=1}^s \bar{\Delta}_{i_j}\right| \leq K_3(x) \eta^{2}.
\end{equation}
Additionally, for some $K_4(x) \in G$, $\forall i_j \in \{1, \ldots, d \}$

\begin{equation} \label{sam:eq:USAM_SGD_cond4}
\mathbb{E} \prod_{j=1}^{ 3}\left|\bar{\Delta}_{\left(i_j\right)}\right| \overset{\text{3. Lemma~\ref{sam:lemma:USAM_SGD}}}{\leq}K_4(x) \eta^{2}.
\end{equation}
Finally, Eq.~\ref{sam:eq:USAM_SGD_cond1}, Eq.~\ref{sam:eq:USAM_SGD_cond2}, Eq.~\ref{sam:eq:USAM_SGD_cond3}, and Eq.~\ref{sam:eq:USAM_SGD_cond4} allow us to conclude the proof.

\end{proof}

\subsection{Formal Derivation - DNSAM}
We now derive an SDE model for the DNSAM iteration given in \eqref{sam:eq:DNSAM_Discr_Update} which we prove to be a 1-order weak approximation of such a discrete iteration. The following result is inspired by \citet[Theorem~1]{li2017stochastic}. We will consider the stochastic process $ X_t \in \mathbb{R}^d $ defined as the solution of the SDE

\begin{equation}\label{sam:eq:DNSAM_SDE}
dX_t = -\nabla \Tilde{f}^{\text{DNSAM}}(X_t) d t +  \left( I_d + \rho \frac{\nabla^2 f(X_t)}{\lVert \nabla f(X_t) \rVert_2} \right) \left(\eta \Sigma^{\text{SGD}}(X_t)\right)^{\frac{1}{2}} dW_t
\end{equation}
where the regularized loss is
$$\Tilde{f}^{\text{DNSAM}}(x) = f(x) + \rho \lVert \nabla f(x) \rVert_2,$$
the covariance matrix is
\begin{equation}\label{sam:eq:DNSAM_Covariance}
    \Sigma^{DNSAM}(x) := \Sigma^{SGD}(x)\left( I_d + 2 \rho \frac{\nabla^2 f(x)}{\lVert \nabla f(x) \rVert} \right)
\end{equation}
and $$\Sigma^{\text{SGD}}(x):=\mathbb{E}\left[\left(\nabla f \left(x\right)-\nabla f_{\gamma}\left(x\right)\right)\left(\nabla f \left(x\right)-\nabla f_{\gamma}\left(x \right)\right)^T\right]
$$ is the usual covariance of SGD.

\begin{mybox}{gray}
\begin{theorem}[Stochastic modified equations] \label{sam:thm:DNSAM_SDE}
Let $0<\eta<1, T>0$ and set $N=\lfloor T / \eta\rfloor$. Let $ x_k \in \mathbb{R}^d, 0 \leq k \leq N$ denote a sequence of DNSAM iterations defined by Eq.~\ref{sam:eq:DNSAM_Discr_Update}. Additionally, let us assume that the noise structure is such that the stochastic gradient can be written as $\nabla f_{\gamma}(x) = \nabla f(x) + Z$ and

\begin{equation}\label{sam:eq:DNSAM_rho_theta_half}
\rho = \mathcal{O}\left(\eta^{\frac{1}{2}}\right).
\end{equation}
Consider the stochastic process $X_t$ defined in Eq.~\ref{sam:eq:DNSAM_SDE} and fix some test function $g \in G$ and suppose that $g$ and its partial derivatives up to order 6 belong to $G$.

Then, under Assumption~\ref{app:ass:regularity_f}, there exists a constant $ C>0 $ independent of $ \eta $ such that for all $ k=0,1, \ldots, N $, we have

$$
\left|\mathbb{E} g\left(X_{k \eta}\right)-\mathbb{E} g\left(x_k\right)\right| \leq C \eta^1 .
$$

That is, the SDE \eqref{sam:eq:DNSAM_SDE} is an order $ 1 $ weak approximation of the DNSAM iterations \eqref{sam:eq:DNSAM_Discr_Update}.
\end{theorem}
\end{mybox}

\begin{mybox}{gray}
\begin{lemma} \label{sam:lemma:DNSAM_SDE}
Under the assumptions of Theorem~\ref{sam:thm:DNSAM_SDE}, let $ 0<\eta<1 $ and consider $ x_k, k \geq 0 $ satisfying the DNSAM iterations \eqref{sam:eq:DNSAM_Discr_Update}
$$
 x_{k+1}=x_k-\eta \nabla f_{\gamma_k}\left(x_k + \rho \frac{\nabla f_{\gamma_k}(x_k)}{\lVert \nabla f(x_k) \rVert}\right)
$$
with $ x_0=x \in \mathbb{R}^d $. Additionally, we define $\partial_{e_i} \Tilde{f}^{\text{DNSAM}}(x) := \partial_{e_i} f(x) + \rho\frac{\sum_j \partial_{e_i+e_j}^{2} f(x) \partial_{e_j}f(x)}{\lVert \nabla f(x) \rVert}$. From the definition the one-step difference $ \bar{\Delta}=x_1-x $, and we indicate with $\bar{\Delta}_{i}$ the $i$-th component of such difference. Then, we have

\begin{enumerate}
\item $ \mathbb{E} \bar{\Delta}_{i}=-\partial_{e_i} \Tilde{f}^{\text{DNSAM}}(x) \eta +\mathcal{O}(\eta \rho^2) \quad \forall i = 1, \ldots,d$;
\item $ \mathbb{E} \bar{\Delta}_{i} \bar{\Delta}_{j}=\partial_{e_i} \Tilde{f}^{\text{DNSAM}}(x) \partial_{e_j} \Tilde{f}^{\text{DNSAM}}(x) \eta^2 + \Sigma^{\text{DNSAM}}_{(i j)} \eta^2 + \mathcal{O}\left(\eta^3 \right)\quad \forall i,j = 1, \ldots,d$;
\item $\mathbb{E} \prod_{j=1}^s \Bar{\Delta_{i_j}} =\mathcal{O}\left(\eta^3\right) \quad \forall s \geq 3, \quad i_j \in \{ 1, \ldots, d\}.$
\end{enumerate}
and all the functions above are evaluated at $ x $.
\end{lemma}
\end{mybox}

\begin{proof}[Proof of Lemma~\ref{sam:lemma:DNSAM_SDE}]
Since the first step is to evaluate $\mathbb{E} \Delta_{i} =- \mathbb{E} \left[ \partial_{e_i} f_{\gamma}\left(x+ \frac{\rho}{\lVert \nabla f(x) \rVert}\nabla f_{\gamma}(x)\right) \eta \right]$, we start by analyzing $ \partial_{e_i} f_{\gamma}\left(x+ \frac{\rho}{\lVert \nabla f(x) \rVert}\nabla f_{\gamma}(x)\right)$, that is the partial derivative in the direction $e_i:=(0, \cdots, 0, \underset{i-th}{1}, 0, \cdots,0)$. Under the noise assumption $\nabla f_{\gamma}(x) = \nabla f(x) + Z$, we have that $\nabla^2 f_{\gamma}(x) = \nabla^2f(x)$. Then, we have that

\begin{equation}
 \partial_{e_i} f_{\gamma}\left(x+ \frac{\rho}{\lVert \nabla f(x) \rVert}\nabla f_{\gamma}(x)\right) = \partial_{e_i} f_{\gamma}(x) + \sum_{\vert \alpha \vert=1}\partial_{e_i+\alpha}^{2} f(x) \rho \frac{\partial_{\alpha}f_{\gamma}(x)}{\lVert \nabla f(x) \rVert} + \mathcal{R}^{\partial_{e_i} f_{\gamma}(x)}_{x,1}\left(\rho \frac{ \nabla f_{\gamma}(x)}{\lVert \nabla f(x) \rVert}\right),
\end{equation}
where the residual is defined in \citet[Eq.~(4)]{folland2005higher}. Therefore, for some constant $c\in (0,1)$, it holds that

\begin{equation}
\mathcal{R}^{\partial_{e_i} f_{\gamma}(x)}_{x,1}\left(\rho \frac{ \nabla f_{\gamma}(x)}{\lVert \nabla f(x) \rVert}\right) = \sum_{\vert \alpha \vert=2} \frac{\partial_{e_i+\alpha}^{3} f_{\gamma}\left(x + c \rho\frac{ \nabla f_{\gamma}(x)}{\lVert \nabla f(x) \rVert}\right) \rho^{2} \left(\frac{ \nabla f_{\gamma}(x)}{\lVert \nabla f(x) \rVert} \right)^{\alpha}}{\alpha !}.
\end{equation}

Combining the last two equations, we obtain
\begin{align} \label{sam:eq:DNSAM_Estim_Rewritten}
\partial_{e_i} f_{\gamma}\left(x+ \frac{\rho}{\lVert \nabla f(x) \rVert}\nabla f_{\gamma}(x)\right)& = \partial_{e_i} f_{\gamma}(x) + \frac{\rho}{\lVert \nabla f(x) \rVert} \sum_{\vert \alpha \vert=1}\partial_{e_i+\alpha}^{2} f(x) \partial_{\alpha}f_{\gamma}(x)\\
& + \rho^2 \sum_{\vert \alpha \vert=2} \frac{\partial_{e_i+\alpha}^{3} f_{\gamma}\left(x + c \rho\frac{ \nabla f_{\gamma}(x)}{\lVert \nabla f(x) \rVert}\right)\left(\frac{ \nabla f_{\gamma}(x)}{\lVert \nabla f(x) \rVert} \right)^{\alpha}}{\alpha !}.
\end{align}
Now, we observe that
\begin{equation}
K_{i}(x) := \left[ \sum_{\vert \alpha \vert=2} \frac{\partial_{e_i+\alpha}^{3} f_{\gamma}\left(x + c \rho\frac{ \nabla f(x)}{\lVert \nabla f(x) \rVert}\right)\left(\frac{ \nabla f_{\gamma}(x)}{\lVert \nabla f(x) \rVert} \right)^{\alpha}}{\alpha !} \right]
\end{equation}
is a finite sum of products of functions that by assumption are in $G$. Therefore, $K_{i}(x) \in G$ and $\Bar{K}_{i}(x) = \mathbb{E} \left[ K_{i}(x) \right] \in G$. Based on these definitions, we rewrite Eq.~\ref{sam:eq:DNSAM_Estim_Rewritten} as
\begin{equation} \label{sam:eq:DNSAM_Estim_Rewritten_1}
 \partial_{e_i} f_{\gamma}\left(x+ \frac{\rho}{\lVert \nabla f(x) \rVert}\nabla f_{\gamma}(x)\right)= \partial_{e_i} f_{\gamma}(x) + \frac{\rho}{\lVert \nabla f(x) \rVert} \sum_{\vert \alpha \vert=1}\partial_{e_i+\alpha}^{2} f(x) \partial_{\alpha}f_{\gamma}(x) + \rho^2 K_{i}(x).
\end{equation}
which implies that
\begin{equation} \label{sam:eq:DNSAM_Estim_Rewritten_2}
\mathbb{E} \left[ \partial_{e_i} f_{\gamma}\left(x+ \frac{\rho}{\lVert \nabla f(x) \rVert}\nabla f_{\gamma}(x)\right) \right] = \partial_{e_i} f(x) + \rho  \frac{ \sum_j \partial_{e_i+e_j}^{2} f(x) \partial_{e_j}f(x)}{\lVert \nabla f(x) \rVert}  + \rho^2 \Bar{K}_{i}(x),
\end{equation}
where we used the unbiasedness property of the stochastic gradients: $\E \nabla f_{\gamma}(x) = \nabla f(x)$. \\

Let us now remember that by definition
\begin{equation} \label{sam:eq:DNSAM_Real_Rewritten}
\partial_{e_i} \Tilde{f}^{\text{DNSAM}}(x)=\partial_{e_i} f(x) + \rho  \frac{ \sum_j \partial_{e_i+e_j}^{2} f(x) \partial_{e_j}f(x)}{\lVert \nabla f(x) \rVert}.
\end{equation}
Therefore, by using Eq.~\ref{sam:eq:DNSAM_Estim_Rewritten_2}, Eq.~\ref{sam:eq:DNSAM_Real_Rewritten}, and the assumption \eqref{sam:eq:DNSAM_rho_theta_half} we have that $\forall i = 1, \ldots,d$,
\begin{equation} \label{sam:eq:DNSAM_Estim_Rewritten_3}
\mathbb{E} \bar{\Delta}_{i} = -\partial_{e_i} \Tilde{f}^{\text{DNSAM}}(x) \eta + \eta \rho^2 \Bar{K}_{i}(x) = -\partial_{e_i} \Tilde{f}^{\text{DNSAM}}(x) \eta + \mathcal{O}\left(\eta^2 \right).
\end{equation}
We now observe that the covariance matrix of the difference between the drift $ \nabla f(x) + \rho \frac{\nabla^2 f(x) \nabla f(x)}{\lVert \nabla f(x) \rVert}$ of the SDE \eqref{sam:eq:DNSAM_SDE} and the gradient $\nabla f_{\gamma}\left(x+ \frac{\rho}{\lVert \nabla f(x) \rVert}\nabla f_{\gamma}(x)\right) = \nabla f_{\gamma}(x) + \rho \frac{\nabla^2 f(x) \nabla f_{\gamma}(x)}{\lVert \nabla f(x) \rVert} + \rho^2 K(x)$ in the discrete algorithm \eqref{sam:eq:DNSAM_Discr_Update} is

\begin{align}
    \Bar{\Sigma} := \mathbb{E} & \left[  \left( \nabla f(x) + \rho \frac{\nabla^2 f(x) \nabla f(x)}{\lVert \nabla f(x) \rVert} - \nabla f_{\gamma}(x) - \rho \frac{\nabla^2 f(x) \nabla f_{\gamma}(x)}{\lVert \nabla f(x) \rVert} - \rho^2 K(x) \right) \right. \\
    & \left. \left( \nabla f(x) + \rho \frac{\nabla^2 f(x) \nabla f(x)}{\lVert \nabla f(x) \rVert} - \nabla f_{\gamma}(x) - \rho \frac{\nabla^2 f(x) \nabla f_{\gamma}(x)}{\lVert \nabla f(x) \rVert} - \rho^2 K(x) \right)^{\top}  \right] \\
    & = \Sigma^{SGD}\left( I_d + 2 \rho \frac{\nabla^2 f(x)}{\lVert \nabla f(x) \rVert} \right) + \mathcal{O}(\rho^2) = \Sigma^{DNSAM}(x) + \mathcal{O}(\rho^2).
\end{align}
Therefore, we have that

\begin{align}
 \mathbb{E} \bar{\Delta}_{i} \bar{\Delta}_{j} = & \text{Cov}(\bar{\Delta}_{i}, \bar{\Delta}_{j}) + \mathbb{E} \bar{\Delta}_{i} \mathbb{E}\bar{\Delta}_{j} \nonumber \\
 & \overset{\eqref{sam:eq:DNSAM_Estim_Rewritten_3}}{=}  \text{Cov}(\bar{\Delta}_{i}, \bar{\Delta}_{j}) + \partial_{e_i} \Tilde{f}^{\text{DNSAM}} \partial_{e_j} \Tilde{f}^{\text{DNSAM}} \eta^2+ \eta^2 \rho^2 ( \partial_{e_i} \Tilde{f}^{\text{DNSAM}} \Bar{K}_{j}(x) + \partial_{e_j} \Tilde{f}^{\text{DNSAM}} \Bar{K}_{i}(x)) \nonumber \\
 & + \eta^2 \rho^4 \Bar{K}_{i}(x) \Bar{K}_{j}(x) \nonumber \\
 & = \text{Cov}(\bar{\Delta}_{i}, \bar{\Delta}_{j}) + \partial_{e_i} \Tilde{f}^{\text{DNSAM}} \partial_{e_j} \Tilde{f}^{\text{DNSAM}} \eta^2 + \mathcal{O}\left(\eta^2 \rho^2 \right) + \mathcal{O}\left(\eta^2 \rho^4 \right) \nonumber \\
 & =\partial_{e_i} \Tilde{f}^{\text{DNSAM}} \partial_{e_j} \Tilde{f}^{\text{DNSAM}} \eta^2+\text{Cov}(\bar{\Delta}_{i}, \bar{\Delta}_{j}) + \mathcal{O}\left(\eta^2 \rho^2 \right) + \mathcal{O}\left(\eta^2 \rho^4 \right) \quad \forall i,j = 1, \ldots,d.\label{sam:eq:DNSAM_Cov_final_step}
\end{align}

By the definitions of $\Sigma^{\text{DNSAM}}$ and of $\Bar{\Sigma}(x)$, we have
\begin{equation}
 \text{Cov}(\bar{\Delta}_{i}, \bar{\Delta}_{j}) = \eta^2\Bar{\Sigma}_{i,j}(x) = \eta^2 \Sigma^{\text{DNSAM}}_{i,j}(x) +\mathcal{O}(\eta^2 \rho^2).
\end{equation}
Therefore, remembering Eq.~\ref{sam:eq:DNSAM_Cov_final_step} and Eq.~\ref{sam:eq:DNSAM_rho_theta_half} we have

\begin{equation}
\mathbb{E} \bar{\Delta}_{i} \bar{\Delta}_{j} =\partial_{e_i} \Tilde{f}^{\text{DNSAM}} \partial_{e_j} \Tilde{f}^{\text{DNSAM}} \eta^2+ \Sigma^{\text{DNSAM}}_{i,j} \eta^2 + \mathcal{O}\left(\eta^3 \right), \quad \forall i,j = 1, \ldots,d.
\end{equation}
Finally, with analogous considerations, it is obvious that under our assumptions

$$
\mathbb{E} \prod_{j=1}^s \bar{\Delta}_{i_j}= \mathcal{O}\left(\eta^s\right) \quad \forall s \geq 3, \quad i_j \in \{1, \ldots, d\}
$$
which in particular implies that
$$
\mathbb{E} \prod_{j=1}^3 \bar{\Delta}_{i_j}= \mathcal{O}\left(\eta^3\right), \quad i_j \in \{1, \ldots, d\}.
$$

\end{proof}

\begin{proof}[Proof of Theorem~\ref{sam:thm:DNSAM_SDE}] 
\label{sam:proof:DNSAM_SDE}
To prove this result, all we need to do is check the conditions in Theorem~\ref{app:thm:milstein_moment_matching}. As we apply Lemma~\ref{app:lem:small_noise_sde_moments}, we make the following choices:

\begin{itemize}
\item $b(x)=-\nabla \Tilde{f}^{\text{DNSAM}}\left(x\right)$;
\item $\sigma(x) =\Sigma^{\text{DNSAM}}(x)^{\frac{1}{2}}$.
\end{itemize}
First of all, we notice that $\forall i = 1, \ldots,d$, it holds that

\begin{itemize}
\item $\mathbb{E} \bar{\Delta}_{i} \overset{\text{1. Lemma~\ref{sam:lemma:DNSAM_SDE}}}{=}-\partial_{e_i} \Tilde{f}^{\text{DNSAM}}(x)\eta+ \mathcal{O}(\eta^2)$;
\item $ \mathbb{E} \Delta_{i} \overset{\text{1. Lemma~\ref{app:lem:small_noise_sde_moments}}}{=} -\partial_{e_i} \Tilde{f}^{\text{DNSAM}}(x)\eta +\mathcal{O}\left(\eta^2\right)$.
\end{itemize}
Therefore, we have that for some $K_1(x) \in G$

\begin{equation}\label{sam:eq:DNSAM_cond1}
\left|\mathbb{E} \Delta_{i}-\mathbb{E} \bar{\Delta}_{i}\right| \leq K_1(x) \eta^{2}, \quad \forall i = 1, \ldots,d.
\end{equation}
Additionally, we notice that $\forall i,j = 1, \ldots,d$, it holds that

\begin{itemize}
\item $ \mathbb{E} \bar{\Delta}_{i} \bar{\Delta}_{j} \overset{\text{2. Lemma~\ref{sam:lemma:DNSAM_SDE}}}{=}\partial_{e_i} \Tilde{f}^{\text{DNSAM}} \partial_{e_j} \Tilde{f}^{\text{DNSAM}} \eta^2+ \Sigma^{\text{DNSAM}}_{i,j} \eta^2 + \mathcal{O}\left(\eta^3 \right)$;
\item $ \mathbb{E} \Delta_{i} \Delta_{j} \overset{\text{2. Lemma~\ref{app:lem:small_noise_sde_moments}}}{=}\partial_{e_i} \Tilde{f}^{\text{DNSAM}} \partial_{e_j} \Tilde{f}^{\text{DNSAM}} \eta^2+ \Sigma^{\text{DNSAM}}_{i,j} \eta^2 + \mathcal{O}\left(\eta^3 \right)$.
\end{itemize}
Therefore, we have that for some $K_2(x) \in G$

\begin{equation}\label{sam:eq:DNSAM_cond2}
\left|\mathbb{E} \Delta_{i} \Delta_{j} - \mathbb{E} \bar{\Delta}_{i} \bar{\Delta}_{j}\right| \leq K_2(x) \eta^{2}, \quad \forall i,j = 1, \ldots,d.
\end{equation}
Additionally, we notice that $\forall s \geq 3, \forall i_j \in \{1, \ldots,d \}$, it holds that

\begin{itemize}
\item $ \mathbb{E} \prod_{j=1}^s \bar{\Delta}_{i_j}\overset{\text{3. Lemma~\ref{sam:lemma:DNSAM_SDE}}}{=}\mathcal{O}\left(\eta^3\right)$;
\item $ \mathbb{E} \prod_{j=1}^s \Delta_{i_j}\overset{\text{3. Lemma~\ref{app:lem:small_noise_sde_moments}}}{=}\mathcal{O}\left(\eta^3\right)$.
\end{itemize}
Therefore, we have that for some $K_3(x) \in G$

\begin{equation}\label{sam:eq:DNSAM_cond3}
\left|\mathbb{E} \prod_{j=1}^s \Delta_{i_j}-\mathbb{E} \prod_{j=1}^s \bar{\Delta}_{i_j}\right| \leq K_3(x) \eta^{2}.
\end{equation}
Additionally, for some $K_4(x) \in G$, $\forall i_j \in \{1, \ldots,d \}$

\begin{equation} \label{sam:eq:DNSAM_cond4}
\mathbb{E} \prod_{j=1}^{ 3}\left|\bar{\Delta}_{\left(i_j\right)}\right| \overset{\text{3. Lemma~\ref{sam:lemma:DNSAM_SDE}}}{\leq}K_4(x) \eta^{2}.
\end{equation}
Finally, Eq.~\ref{sam:eq:DNSAM_cond1}, Eq.~\ref{sam:eq:DNSAM_cond2}, Eq.~\ref{sam:eq:DNSAM_cond3}, and Eq.~\ref{sam:eq:DNSAM_cond4} allow us to conclude the proof.

\end{proof}

\subsubsection{DNSAM is SGD if \texorpdfstring{$\rho = \mathcal{O}(\eta)$}{Lg} }

The following result is inspired by \citet[Theorem~1]{li2017stochastic}. We will consider the stochastic process $ X_t \in \mathbb{R}^d $ defined as the solution of the SDE
\begin{equation}\label{sam:eq:DNSAM_SGD_SDE}
d X_t=-\nabla f\left(X_t\right) d t+\left(\eta \Sigma^{\text{SGD}}\left(X_t\right)\right)^{1 / 2} d W_t
\end{equation}

Such that $X_0=x_0$ and $$\Sigma^{\text{SGD}}(x):=\mathbb{E}\left[\left(\nabla f \left(x\right)-\nabla f_{\gamma}\left(x\right)\right)\left(\nabla f \left(x\right)-\nabla f_{\gamma}\left(x \right)\right)^T\right]
$$

\begin{mybox}{gray}
\begin{theorem}[Stochastic modified equations] \label{sam:thm:DNSAM_SGD}
Let $0<\eta<1, T>0$ and set $N=\lfloor T / \eta\rfloor$. Let $ x_k \in \mathbb{R}^d, 0 \leq k \leq N$ denote a sequence of DNSAM iterations defined by Eq.~\ref{sam:eq:DNSAM_Discr_Update}. Additionally, let us take

\begin{equation}\label{sam:eq:DNSAM_SGD_rho}
\rho = \mathcal{O}\left(\eta^{1}\right).
\end{equation}
Consider the stochastic process $X_t$ defined in Eq.~\ref{sam:eq:DNSAM_SGD_SDE} and fix some test function $g \in G$ and suppose that $g$ and its partial derivatives up to order 6 belong to $G$.
Then, under Assumption~\ref{app:ass:regularity_f}, there exists a constant $ C>0 $ independent of $ \eta $ such that for all $ k=0,1, \ldots, N $, we have

$$
\left|\mathbb{E} g\left(X_{k \eta}\right)-\mathbb{E} g\left(x_k\right)\right| \leq C \eta^1 .
$$

That is, the SDE \eqref{sam:eq:DNSAM_SGD_SDE} is an order $ 1 $ weak approximation of the DNSAM iterations \eqref{sam:eq:DNSAM_Discr_Update}.
\end{theorem}
\end{mybox}

\begin{proof}
    The proof is analogous to that of Theorem~\ref{sam:thm:USAM_SGD} presented before and of Theorem~\ref{sam:thm:SAM_SGD} presented later.
\end{proof}

\subsection{Formal Derivation - SAM} \label{sam:sec:formal_SAM}

The following result is inspired by \citet[Theorem~1]{li2017stochastic}. We will consider the stochastic process $ X_t \in \mathbb{R}^d $ defined as the solution of the SDE

\begin{equation}\label{sam:eq:SAM_SDE}
dX_t = -\nabla \Tilde{f}^{\text{SAM}}(X_t) d t + \sqrt{\eta}\left( \Sigma^{\text{SGD}}(X_t)+ \rho \left( \Hat{\Sigma}(X_t) + \Hat{\Sigma}(X_t) ^{\top} \right) \right)^{\frac{1}{2}}dW_t
\end{equation}
where $$\Sigma^{\text{SGD}}(x):=\mathbb{E}\left[\left(\nabla f \left(x\right)-\nabla f_{\gamma}\left(x\right)\right)\left(\nabla f \left(x\right)-\nabla f_{\gamma}\left(x \right)\right)^T\right]
$$
is the usual covariance of SGD, while

\begin{equation} \label{sam:eq:SAM_sigma_star}
\Hat{\Sigma}(x) :=\mathbb{E} \left[ \left( \nabla f\left(x\right) - \nabla f_{\gamma}\left(x\right) \right)\left( \E \left[\frac{\nabla^2 f_{\gamma}(x)\nabla f_{\gamma}(x) }{\lVert \nabla f_{\gamma}(x) \rVert_2} \right]- \frac{\nabla^2 f_{\gamma}(x)\nabla f_{\gamma}(x) }{\lVert \nabla f_{\gamma}(x) \rVert_2} \right)^{\top} \right]
\end{equation}
and $$\Tilde{f}^{\text{SAM}}(x):= f(x) + \rho \mathbb{E} \left[ \lVert \nabla f_{\gamma}(x) \rVert_2\right].$$ In the following, we will use the notation

\begin{equation}\label{sam:eq:SAM_Covariance}
\Sigma^{\text{SAM}}(x):= \left( \Sigma^{\text{SGD}}(X_t)+ \rho \left( \Hat{\Sigma}(X_t) + \Hat{\Sigma}(X_t) ^{\top} \right) \right).
\end{equation}

\begin{mybox}{gray}
\begin{theorem}[Stochastic modified equations] \label{sam:thm:SAM_SDE}
Let $0<\eta<1, T>0$ and set $N=\lfloor T / \eta\rfloor$. Let $ x_k \in \mathbb{R}^d, 0 \leq k \leq N$ denote a sequence of SAM iterations defined by Eq.~\ref{sam:eq:SAM_Discr_Update}. Additionally, let us take

\begin{equation}\label{sam:eq:SAM_rho_theta_half}
\rho = \mathcal{O}\left(\eta^{\frac{1}{2}}\right).
\end{equation}
Consider the stochastic process $X_t$ defined in Eq.~\ref{sam:eq:SAM_SDE} and fix some test function $g \in G$ and suppose that $g$ and its partial derivatives up to order 6 belong to $G$.

Then, under Assumption~\ref{app:ass:regularity_f}, there exists a constant $ C>0 $ independent of $ \eta $ such that for all $ k=0,1, \ldots, N $, we have

$$
\left|\mathbb{E} g\left(X_{k \eta}\right)-\mathbb{E} g\left(x_k\right)\right| \leq C \eta^1 .
$$

That is, the SDE \eqref{sam:eq:SAM_SDE} is an order $ 1 $ weak approximation of the SAM iterations \eqref{sam:eq:SAM_Discr_Update}.
\end{theorem}
\end{mybox}

\begin{remark}\label{sam:remark:guarantee}
Denote by $b$ and $\sigma $ the (Borel measurable) drift and diffusion coefficient in (\ref{sam:eq:SAM_SDE}), respectively. Suppose that there exists a
non-negative function $F\in L^{d+1}(\left[ 0,\infty \right) \times \mathbb{R}%
^{d})$ such that%
\begin{equation}
\left\Vert b(t,x)\right\Vert \leq K+F(t,x)  \label{sam:A1}
\end{equation}%
$dt\times dx-a.e.$ for some constant $K\geq 0$. Further, assume that $\sigma \sigma ^{\top }$ is strongly elliptic, that is there exists a $\delta \in (0,1)$ such that for all $t\geq 0$, $x\in
\mathbb{R}^{d}$%
\begin{equation}
\delta I_d\leq \sigma \sigma ^{\top }(t,x)\leq \delta ^{-1}I_d,  \label{sam:A2}
\end{equation}%
where $I_d\in \mathbb{R}^{d\times d}$ is the unit matrix. Then there exists a (global) weak solution to (\ref{sam:eq:SAM_SDE}). Moreover, if there is a (global) weak solution to (\ref{sam:eq:SAM_SDE}), $b\in L_{loc}^{2d+2}(\left[ 0,\infty \right) \times \mathbb{R}^{d})$, $\sigma $ is locally Lipschitz continuous uniformly in
time and if (\ref{sam:A2}) holds, then there exists a unique strong solution to (%
\ref{sam:eq:SAM_SDE}). \citep[See][]{GM}.
\end{remark}

\begin{mybox}{gray}
\begin{lemma} \label{sam:lemma:SAM_SDE}
Under the assumptions of Theorem~\ref{sam:thm:SAM_SDE}, let $ 0<\eta<1 $ and consider $ x_k, k \geq 0 $ satisfying the SAM iterations \eqref{sam:eq:SAM_Discr_Update}
$$
 x_{k+1}=x_k-\eta \nabla f_{\gamma_k}\left(x_k + \rho \frac{\nabla f_{\gamma_k}(x_k)}{\lVert \nabla f_{\gamma}(x_k) \rVert}\right)
$$
with $ x_0=x \in \mathbb{R}^d $. Additionally, we define $\partial_{e_i} \Tilde{f}^{\text{SAM}}(x) := \partial_{e_i} f(x) + \rho\mathbb{E} \left[ \frac{\sum_j \partial_{e_i+e_j}^{2} f_{\gamma}(x) \partial_{e_j}f_{\gamma}(x)}{\lVert \nabla f_{\gamma}(x) \rVert} \right]$. From the definition the one-step difference $ \bar{\Delta}=x_1-x $, then we have

\begin{enumerate}
\item $ \mathbb{E} \bar{\Delta}_{i}=-\partial_{e_i} \Tilde{f}^{\text{SAM}}(x) \eta +\mathcal{O}(\eta \rho^2) \quad \forall i = 1, \ldots,d$;
\item $ \mathbb{E} \bar{\Delta}_{i} \bar{\Delta}_{j}=\partial_{e_i} \Tilde{f}^{\text{SAM}}(x) \partial_{e_j} \Tilde{f}^{\text{SAM}}(x) \eta^2 + \Sigma^{\text{SAM}}_{(i j)} \eta^2 + \mathcal{O}\left(\eta^3 \right)\quad \forall i,j = 1, \ldots,d$;
\item $\mathbb{E} \prod_{j=1}^s \Bar{\Delta}_{i_j} =\mathcal{O}\left(\eta^3\right) \quad \forall s \geq 3, \quad i_j \in \{ 1, \ldots, d\}.$
\end{enumerate}
and all the functions above are evaluated at $ x $.
\end{lemma}
\end{mybox}

\begin{proof}[Proof of Lemma~\ref{sam:lemma:SAM_SDE}]
Since the first step is to evaluate $\mathbb{E} \Delta_{i} =- \mathbb{E} \left[ \partial_{e_i} f_{\gamma}\left(x+ \frac{\rho}{\lVert \nabla f_{\gamma}(x) \rVert}\nabla f_{\gamma}(x)\right) \eta \right]$, we start by analyzing $ \partial_{e_i} f_{\gamma}\left(x+ \frac{\rho}{\lVert \nabla f_{\gamma}(x) \rVert}\nabla f_{\gamma}(x)\right)$, that is the partial derivative in the direction $e_i:=(0, \cdots, 0, \underset{i-th}{1}, 0, \cdots,0)$. Then, we have that

\begin{equation}
 \partial_{e_i} f_{\gamma}\left(x+ \frac{\rho}{\lVert \nabla f_{\gamma}(x) \rVert}\nabla f_{\gamma}(x)\right) = \partial_{e_i} f_{\gamma}(x) + \sum_{\vert \alpha \vert=1}\partial_{e_i+\alpha}^{2} f_{\gamma}(x) \rho \frac{\partial_{\alpha}f_{\gamma}(x)}{\lVert \nabla f_{\gamma}(x) \rVert} + \mathcal{R}^{\partial_{e_i} f_{\gamma}(x)}_{x,1}\left(\rho \frac{ \nabla f_{\gamma}(x)}{\lVert \nabla f_{\gamma}(x) \rVert}\right)
\end{equation}
Where the residual is defined in \citet[Eq.~(4)]{folland2005higher}. Therefore, for some constant $c\in (0,1)$, it holds that

\begin{equation}
\mathcal{R}^{\partial_{e_i} f_{\gamma}(x)}_{x,1}\left(\rho \frac{ \nabla f_{\gamma}(x)}{\lVert \nabla f_{\gamma}(x) \rVert}\right) = \sum_{\vert \alpha \vert=2} \frac{\partial_{e_i+\alpha}^{3} f_{\gamma}\left(x + c \rho\frac{ \nabla f_{\gamma}(x)}{\lVert \nabla f_{\gamma}(x) \rVert}\right) \rho^{2} \left(\frac{ \nabla f_{\gamma}(x)}{\lVert \nabla f_{\gamma}(x) \rVert} \right)^{\alpha}}{\alpha !}.
\end{equation}
Therefore, we can rewrite it as

\begin{align} \label{sam:eq:SAM_Estim_Rewritten}
\partial_{e_i} f_{\gamma}\left(x+ \frac{\rho}{\lVert \nabla f_{\gamma}(x) \rVert}\nabla f_{\gamma}(x)\right)& = \partial_{e_i} f_{\gamma}(x) + \frac{\rho}{\lVert \nabla f_{\gamma}(x) \rVert} \sum_{\vert \alpha \vert=1}\partial_{e_i+\alpha}^{2} f_{\gamma}(x) \partial_{\alpha}f_{\gamma}(x)\\
& + \rho^2 \sum_{\vert \alpha \vert=2} \frac{\partial_{e_i+\alpha}^{3} f_{\gamma}\left(x + c \rho\frac{ \nabla f_{\gamma}(x)}{\lVert \nabla f_{\gamma}(x) \rVert}\right)\left(\frac{ \nabla f_{\gamma}(x)}{\lVert \nabla f_{\gamma}(x) \rVert} \right)^{\alpha}}{\alpha !}.
\end{align}
Now, we observe that
\begin{equation}
K_{i}(x) := \left[ \sum_{\vert \alpha \vert=2} \frac{\partial_{e_i+\alpha}^{3} f_{\gamma}\left(x + c \rho\frac{ \nabla f_{\gamma}(x)}{\lVert \nabla f_{\gamma}(x) \rVert}\right)\left(\frac{ \nabla f_{\gamma}(x)}{\lVert \nabla f_{\gamma}(x) \rVert} \right)^{\alpha}}{\alpha !} \right]
\end{equation}
is a finite sum of products of functions that by assumption are in $G$. Therefore, $K_{i}(x) \in G$ and $\Bar{K}_{i}(x) = \mathbb{E} \left[ K_{i}(x) \right] \in G$. Based on these definitions, we rewrite Eq.~\ref{sam:eq:SAM_Estim_Rewritten} as
\begin{equation} \label{sam:eq:SAM_Estim_Rewritten_1}
 \partial_{e_i} f_{\gamma}\left(x+ \frac{\rho}{\lVert \nabla f_{\gamma}(x) \rVert}\nabla f_{\gamma}(x)\right)= \partial_{e_i} f_{\gamma}(x) + \frac{\rho}{\lVert \nabla f_{\gamma}(x) \rVert} \sum_{\vert \alpha \vert=1}\partial_{e_i+\alpha}^{2} f_{\gamma}(x) \partial_{\alpha}f_{\gamma}(x) + \rho^2 K_{i}(x).
\end{equation}
which implies that

\begin{equation} \label{sam:eq:SAM_Estim_Rewritten_2}
\mathbb{E} \left[ \partial_{e_i} f_{\gamma}\left(x+ \frac{\rho}{\lVert \nabla f_{\gamma}(x) \rVert}\nabla f_{\gamma}(x)\right) \right] = \partial_{e_i} f(x) + \rho \mathbb{E} \left[ \frac{ \sum_j \partial_{e_i+e_j}^{2} f_{\gamma}(x) \partial_{e_j}f_{\gamma}(x)}{\lVert \nabla f_{\gamma}(x) \rVert} \right] + \rho^2 \Bar{K}_{i}(x).
\end{equation}
Let us now remember that

\begin{equation} \label{sam:eq:SAM_Real_Rewritten}
\partial_{e_i} \Tilde{f}^{\text{SAM}}(x)=\partial_{e_i} \left( f(x) + \rho \mathbb{E} \left[ \lVert \nabla f_{\gamma}(x) \rVert_2 \right] \right) = \partial_{e_i} f(x) + \rho \mathbb{E} \left[ \frac{ \sum_j \partial_{e_i+e_j}^{2} f_{\gamma}(x) \partial_{e_j}f_{\gamma}(x)}{\lVert \nabla f_{\gamma}(x) \rVert} \right]
\end{equation}

Therefore, by using Eq.~\ref{sam:eq:SAM_Estim_Rewritten_2}, Eq.~\ref{sam:eq:SAM_Real_Rewritten}, and the assumption \eqref{sam:eq:SAM_rho_theta_half} we have that $\forall i = 1, \ldots,d$

\begin{equation} \label{sam:eq:SAM_Estim_Rewritten_3}
\mathbb{E} \bar{\Delta}_{i} = -\partial_{e_i} \Tilde{f}^{\text{SAM}}(x) \eta + \eta \rho^2 \Bar{K}_{i}(x) = -\partial_{e_i} \Tilde{f}^{\text{SAM}}(x) \eta + \mathcal{O}\left(\eta^2 \right).
\end{equation}
Additionally, we have that

\begin{align}
 \mathbb{E} \bar{\Delta}_{i} \bar{\Delta}_{j} = & \text{Cov}(\bar{\Delta}_{i}, \bar{\Delta}_{j}) + \mathbb{E} \bar{\Delta}_{i} \mathbb{E}\bar{\Delta}_{j} \nonumber \\
 & \overset{\eqref{sam:eq:SAM_Estim_Rewritten_3}}{=}  \text{Cov}(\bar{\Delta}_{i}, \bar{\Delta}_{j}) + \partial_{e_i} \Tilde{f}^{\text{SAM}} \partial_{e_j} \Tilde{f}^{\text{SAM}} \eta^2+ \eta^2 \rho^2 ( \partial_{e_i} \Tilde{f}^{\text{SAM}} \Bar{K}_{j}(x) + \partial_{e_j} \Tilde{f}^{\text{SAM}} \Bar{K}_{i}(x)) \nonumber \\
 & + \eta^2 \rho^4 \Bar{K}_{i}(x) \Bar{K}_{j}(x) \nonumber \\
 & = \text{Cov}(\bar{\Delta}_{i}, \bar{\Delta}_{j}) + \partial_{e_i} \Tilde{f}^{\text{SAM}} \partial_{e_j} \Tilde{f}^{\text{SAM}} \eta^2 + \mathcal{O}\left(\eta^2 \rho^2 \right) + \mathcal{O}\left(\eta^2 \rho^4 \right) \nonumber \\
 & =\partial_{e_i} \Tilde{f}^{\text{SAM}} \partial_{e_j} \Tilde{f}^{\text{SAM}} \eta^2+\text{Cov}(\bar{\Delta}_{i}, \bar{\Delta}_{j}) + \mathcal{O}\left(\eta^2 \rho^2 \right) + \mathcal{O}\left(\eta^2 \rho^4 \right) \quad \forall i,j = 1, \ldots,d.\label{sam:eq:SAM_Cov_final_step}
\end{align}
Let us now recall the expression \eqref{sam:eq:SAM_sigma_star} of $\Hat{\Sigma}$ and the expression \eqref{sam:eq:SAM_Covariance} of $\Sigma^{\text{SAM}}$. Then, we automatically have that

\begin{equation}
 \text{Cov}(\bar{\Delta}_{i}, \bar{\Delta}_{j}) =\eta^2 \left( \Sigma^{\text{SGD}}_{i,j}(x) + \rho \left[ \Hat{\Sigma}_{i,j}(x)+ \Hat{\Sigma}_{i,j}(x)^{\top} \right] + \mathcal{O}(\rho^2) \right) = \eta^2 \Sigma^{\text{SAM}}_{i,j}(x) +\mathcal{O}(\eta^2 \rho^2).
\end{equation}
Therefore, remembering Eq.~\ref{sam:eq:SAM_Cov_final_step} and Eq.~\ref{sam:eq:SAM_rho_theta_half} we have

\begin{equation}
\mathbb{E} \bar{\Delta}_{i} \bar{\Delta}_{j} =\partial_{e_i} \Tilde{f}^{\text{SAM}} \partial_{e_j} \Tilde{f}^{\text{SAM}} \eta^2+ \Sigma^{\text{SAM}}_{i,j} \eta^2 + \mathcal{O}\left(\eta^3 \right), \quad \forall i,j = 1, \ldots,d.
\end{equation}
Finally, with analogous considerations, it is obvious that under our assumptions

$$
\mathbb{E} \prod_{j=1}^s \bar{\Delta}_{i_j}= \mathcal{O}\left(\eta^s\right) \quad \forall s \geq 3, \quad i_j \in \{1, \ldots, d\}
$$
which in particular implies that
$$
\mathbb{E} \prod_{j=1}^3 \bar{\Delta}_{i_j}= \mathcal{O}\left(\eta^3\right), \quad i_j \in \{1, \ldots, d\}.
$$

\end{proof}

\begin{proof}[Proof of Theorem~\ref{sam:thm:SAM_SDE}] 
\label{sam:proof:SAM_SDE}
To prove this result, all we need to do is check the conditions in Theorem~\ref{app:thm:milstein_moment_matching}. As we apply Lemma~\ref{app:lem:small_noise_sde_moments}, we make the following choices:

\begin{itemize}
\item $b(x)=-\nabla \Tilde{f}^{\text{SAM}}\left(x\right)$;
\item $\sigma(x) =\Sigma^{\text{SAM}}(x)^{\frac{1}{2}}$.
\end{itemize}
First of all, we notice that $\forall i = 1, \ldots,d$, it holds that

\begin{itemize}
\item $\mathbb{E} \bar{\Delta}_{i} \overset{\text{1. Lemma~\ref{sam:lemma:SAM_SDE}}}{=}-\partial_{e_i} \Tilde{f}^{\text{SAM}}(x)\eta+ \mathcal{O}(\eta^2)$;
\item $ \mathbb{E} \Delta_{i} \overset{\text{1. Lemma~\ref{app:lem:small_noise_sde_moments}}}{=} -\partial_{e_i} \Tilde{f}^{\text{SAM}}(x)\eta +\mathcal{O}\left(\eta^2\right)$.
\end{itemize}
Therefore, we have that for some $K_1(x) \in G$

\begin{equation}\label{sam:eq:SAM_cond1}
\left|\mathbb{E} \Delta_{i}-\mathbb{E} \bar{\Delta}_{i}\right| \leq K_1(x) \eta^{2}, \quad \forall i = 1, \ldots,d.
\end{equation}
Additionally, we notice that $\forall i,j = 1, \ldots,d$, it holds that

\begin{itemize}
\item $ \mathbb{E} \bar{\Delta}_{i} \bar{\Delta}_{j} \overset{\text{2. Lemma~\ref{sam:lemma:SAM_SDE}}}{=}\partial_{e_i} \Tilde{f}^{\text{SAM}} \partial_{e_j} \Tilde{f}^{\text{SAM}} \eta^2+ \Sigma^{\text{SAM}}_{i,j} \eta^2 + \mathcal{O}\left(\eta^3 \right)$;
\item $ \mathbb{E} \Delta_{i} \Delta_{j} \overset{\text{2. Lemma~\ref{app:lem:small_noise_sde_moments}}}{=}\partial_{e_i} \Tilde{f}^{\text{SAM}} \partial_{e_j} \Tilde{f}^{\text{SAM}} \eta^2+ \Sigma^{\text{SAM}}_{i,j} \eta^2 + \mathcal{O}\left(\eta^3 \right)$.
\end{itemize}
Therefore, we have that for some $K_2(x) \in G$

\begin{equation}\label{sam:eq:SAM_cond2}
\left|\mathbb{E} \Delta_{i} \Delta_{j} - \mathbb{E} \bar{\Delta}_{i} \bar{\Delta}_{j}\right| \leq K_2(x) \eta^{2}, \quad \forall i,j = 1, \ldots,d.
\end{equation}
Additionally, we notice that $\forall s \geq 3, \forall i_j \in \{1, \ldots,d \}$, it holds that

\begin{itemize}
\item $ \mathbb{E} \prod_{j=1}^s \bar{\Delta}_{i_j}\overset{\text{3. Lemma~\ref{sam:lemma:SAM_SDE}}}{=}\mathcal{O}\left(\eta^3\right)$;
\item $ \mathbb{E} \prod_{j=1}^s \Delta_{i_j}\overset{\text{3. Lemma~\ref{app:lem:small_noise_sde_moments}}}{=}\mathcal{O}\left(\eta^3\right)$.
\end{itemize}
Therefore, we have that for some $K_3(x) \in G$

\begin{equation}\label{sam:eq:SAM_cond3}
\left|\mathbb{E} \prod_{j=1}^s \Delta_{i_j}-\mathbb{E} \prod_{j=1}^s \bar{\Delta}_{i_j}\right| \leq K_3(x) \eta^{2}.
\end{equation}
Additionally, for some $K_4(x) \in G$, $\forall i_j \in \{1, \ldots,d \}$

\begin{equation} \label{sam:eq:SAM_cond4}
\mathbb{E} \prod_{j=1}^{ 3}\left|\bar{\Delta}_{\left(i_j\right)}\right| \overset{\text{3. Lemma~\ref{sam:lemma:USAM_SDE}}}{\leq}K_4(x) \eta^{2}.
\end{equation}
Finally, Eq.~\ref{sam:eq:SAM_cond1}, Eq.~\ref{sam:eq:SAM_cond2}, Eq.~\ref{sam:eq:SAM_cond3}, and Eq.~\ref{sam:eq:SAM_cond4} allow us to conclude the proof.

\end{proof}

\begin{mybox}{gray}
\begin{corollary}\label{sam:thm:SAM_SDE_Simplified}
Let us take the same assumptions as Theorem~\ref{sam:thm:SAM_SDE}. Additionally, let us assume that the dynamics is near the minimizer. In this case, the noise structure is such that the stochastic gradient can be written as $\nabla f_{\gamma}(x) = \nabla f(x) + Z$ such that $Z$ is the noise that does not depend on $x$. In this case, the SDE \eqref{sam:eq:SAM_SDE} becomes

\begin{equation}\label{sam:eq:SAM_SDE_Simpler}
dX_t  = -\nabla \Tilde{f}^{\text{SAM}}(X_t) d t +  \sqrt{\eta\left( \Sigma^{\text{SGD}}(X_t)+ \rho H_t \left( \Bar{\Sigma}(X_t) + \Bar{\Sigma}(X_t) ^{\top} \right) \right)}dW_t
\end{equation}
where $H_t := \nabla^2 f(X_t)$ and $\Bar{\Sigma}(x)$ is defined as

\begin{equation} \label{sam:eq:SAM_sigma_bar}
\mathbb{E} \left[ \left( \nabla f\left(x\right) - \nabla f_{\gamma}\left(x\right) \right) \left( \E \left[\frac{\nabla f_{\gamma}(x) }{\lVert \nabla f_{\gamma}(x) \rVert_2} \right]- \frac{\nabla f_{\gamma}(x) }{\lVert \nabla f_{\gamma}(x) \rVert_2} \right)^{\top} \right],
\end{equation}
and $\Tilde{f}^{\text{SAM}}(x):= f(x) + \rho \mathbb{E} \left[ \lVert \nabla f_{\gamma}(x) \rVert_2\right].$
\end{corollary}
\end{mybox}

\begin{proof}[Proof of Corollary~\ref{sam:thm:SAM_SDE_Simplified}]
It follows immediately by substituting the expression for the perturbed gradient.

\end{proof}

\subsubsection{SAM is SGD if \texorpdfstring{$\rho = \mathcal{O}(\eta)$}{Lg} }

The following result is inspired by \citet[Theorem~1]{li2017stochastic}. We will consider the stochastic process $ X_t \in \mathbb{R}^d $ defined as the solution of the SDE
\begin{equation}\label{sam:eq:SAM_SGD_SDE}
d X_t=-\nabla f\left(X_t\right) d t+\left(\eta \Sigma^{\text{SGD}}\left(X_t\right)\right)^{1 / 2} d W_t
\end{equation}

Such that $X_0=x_0$ and $$\Sigma^{\text{SGD}}(x):=\mathbb{E}\left[\left(\nabla f \left(x\right)-\nabla f_{\gamma}\left(x\right)\right)\left(\nabla f \left(x\right)-\nabla f_{\gamma}\left(x \right)\right)^T\right]
$$

\begin{mybox}{gray}
\begin{theorem}[Stochastic modified equations] \label{sam:thm:SAM_SGD}
Let $0<\eta<1, T>0$ and set $N=\lfloor T / \eta\rfloor$. Let $ x_k \in \mathbb{R}^d, 0 \leq k \leq N$ denote a sequence of SAM iterations defined by Eq.~\ref{sam:eq:SAM_Discr_Update}. Additionally, let us take

\begin{equation}\label{sam:eq:SAM_SGD_rho}
\rho = \mathcal{O}\left(\eta^{1}\right).
\end{equation}
Consider the stochastic process $X_t$ defined in Eq.~\ref{sam:eq:SAM_SGD_SDE} and fix some test function $g \in G$ and suppose that $g$ and its partial derivatives up to order 6 belong to $G$.
Then, under Assumption~\ref{app:ass:regularity_f}, there exists a constant $ C>0 $ independent of $ \eta $ such that for all $ k=0,1, \ldots, N $, we have

$$
\left|\mathbb{E} g\left(X_{k \eta}\right)-\mathbb{E} g\left(x_k\right)\right| \leq C \eta^1 .
$$

That is, the SDE \eqref{sam:eq:SAM_SGD_SDE} is an order $ 1 $ weak approximation of the SAM iterations \eqref{sam:eq:SAM_Discr_Update}.
\end{theorem}
\end{mybox}

\begin{lemma}\label{sam:lemma:SAM_SGD}
Under the assumptions of Theorem~\ref{sam:thm:SAM_SGD}, let $ 0<\eta<1 $. Consider $ x_k, k \geq 0 $ satisfying the SAM iterations
$$
x_{k+1}=x_k-\eta \nabla f_{\gamma_k}\left(x_k + \rho \frac{\nabla f_{\gamma_k}(x_k)}{\lVert \nabla f_{\gamma_k}(x_k) \rVert}\right)
$$
with $ x_0=x \in \mathbb{R}^d $. From the definition the one-step difference $ \bar{\Delta}=x_1-x $, then we have

\begin{enumerate}
\item $ \mathbb{E} \bar{\Delta}_{i}=-\partial_{e_i}f(x)\eta+ \mathcal{O}(\eta^2) \quad \forall i = 1, \ldots,d$.
\item $ \mathbb{E} \bar{\Delta}_{i} \bar{\Delta}_{j}=\partial_{e_i} f \partial_{e_j} f \eta^2+\Sigma^{\text{SGD}}_{(i j)} \eta^2 + \mathcal{O}\left(\eta^3 \right)\quad \forall i,j = 1, \ldots,d$.
\item $\mathbb{E} \prod_{j=1}^s \bar{\Delta}_{i_j} =\mathcal{O}\left(\eta^3\right) \quad \forall s \geq 3, \quad i_j \in \{ 1, \ldots, d\}.$
\end{enumerate}
All functions above are evaluated at $ x $.
\end{lemma}

\begin{proof}[Proof of Lemma~\ref{sam:lemma:SAM_SGD}]
First of all, we write that

\begin{equation}\label{sam:eq:SAM_SGD_Estim}
 \partial_{e_i} f_{\gamma}\left(x + \rho \frac{\nabla f_{\gamma}(x)}{\lVert \nabla f_{\gamma}(x) \rVert}\right)= \partial_{e_i} f_{\gamma}(x) + \mathcal{R}^{\partial_{e_i} f_{\gamma}(x)}_{x,0}\left(\rho \frac{\nabla f_{\gamma}(x)}{\lVert \nabla f_{\gamma}(x) \rVert}\right),
\end{equation}
where the residual is defined in \citet[Eq.~(4)]{folland2005higher}. Therefore, for some constant $c\in (0,1)$, it holds that

\begin{equation}\label{sam:eq:SAM_SGD_Taylor}
\mathcal{R}^{\partial_{e_i} f_{\gamma}(x)}_{x,0}\left(\rho \frac{\nabla f_{\gamma}(x)}{\lVert \nabla f_{\gamma}(x) \rVert}\right) = \sum_{\vert \alpha \vert=1} \frac{\partial_{e_i+\alpha}^{2} f_{\gamma}\left(x + c \rho \frac{\nabla f_{\gamma}(x)}{\lVert \nabla f_{\gamma}(x) \rVert}\right) \rho^{1} \left( \frac{\nabla f_{\gamma}(x)}{\lVert \nabla f_{\gamma}(x) \rVert} \right)^{\alpha}}{\alpha !}.
\end{equation}
Let us now observe that $\mathcal{R}^{\partial_{e_i} f_{\gamma}(x)}_{x,0}\left(\rho \frac{\nabla f_{\gamma}(x)}{\lVert \nabla f_{\gamma}(x) \rVert}\right)$ is a finite sum of products of functions in $G$ and that, therefore, it lies in $G$. Additionally, given its expression Eq.~\ref{sam:eq:SAM_SGD_Taylor}, we can factor out a common $\rho$ and have that $K(x) = \rho K_1(x)$ for some function $K_1(x) \in G$. Therefore, we rewrite Eq.~\ref{sam:eq:SAM_SGD_Estim} as

\begin{equation}\label{sam:eq:SAM_SGD_Estim_Rewritten}
\partial_{e_i} f_{\gamma}\left(x + \rho \frac{\nabla f_{\gamma}(x)}{\lVert \nabla f_{\gamma}(x) \rVert}\right) = \partial_{e_i} f_{\gamma}(x) + \rho K_1(x).
\end{equation}
First of all, we notice that if we define $ \Bar{K}_1(x) = \mathbb{E} \left[ K_{1}(x) \right]$, also $\Bar{K}_1(x) \in G$. Therefore, it holds that
\begin{equation}\label{sam:eq:SAM_SGD_Estim_Rewritten_2}
\mathbb{E} \left[ \partial_{e_i} f_{\gamma}\left(x + \rho \frac{\nabla f_{\gamma}(x)}{\lVert \nabla f_{\gamma}(x) \rVert}\right) \right] \overset{\eqref{sam:eq:SAM_SGD_Estim_Rewritten}}{=} \partial_{e_i} f(x) + \rho \Bar{K}_1(x)
\end{equation}
Therefore, using assumption \eqref{sam:eq:SAM_SGD_rho}, $\forall i = 1, \ldots,d$, we have that

\begin{equation}
\mathbb{E} \bar{\Delta}_{i} = -\partial_{e_i}f(x)\eta+ \eta \rho \Bar{K}_i(x)= -\partial_{e_i} f(x)\eta + \mathcal{O}\left(\eta^2\right)
\end{equation}
Additionally, by keeping in mind the definition of the covariance matrix $\Sigma$, We immediately have

\begin{align}
 \mathbb{E} \bar{\Delta}_{i} \bar{\Delta}_{j} \overset{\eqref{sam:eq:SAM_SGD_Estim_Rewritten}}{=} & Cov(\bar{\Delta}_{i}, \bar{\Delta}_{j}) + \mathbb{E} \bar{\Delta}_{i} \mathbb{E}\bar{\Delta}_{j} \nonumber \\
 & = \Sigma^{\text{SGD}}_{(i j)} \eta^2 + \partial_{e_i} f \partial_{e_j} f \eta^2+ \eta^2 \rho ( \partial_{e_i} f \Bar{K}_j(x) + \partial_{e_j} f \Bar{K}_i(x)) + \eta^2 \rho^2 \Bar{K}_i(x) \Bar{K}_j(x) \nonumber \\
 & = \Sigma^{\text{SGD}}_{(i j)} \eta^2 + \partial_{e_i} f \partial_{e_j} f \eta^2+ \mathcal{O}\left(\eta^2 \rho\right) + \mathcal{O}\left(\eta^2 \rho^2 \right) \nonumber \\
 & = \partial_{e_i} f \partial_{e_j} f \eta^2+\Sigma^{\text{SGD}}_{(i j)} \eta^2 + \mathcal{O}\left(\eta^3\right) \quad \forall i,j = 1, \ldots,d
\end{align}
Finally, with analogous considerations, it is obvious that under our assumptions

$$
\mathbb{E} \prod_{j=1}^s \bar{\Delta}_{i_j}= \mathcal{O}\left(\eta^3\right) \quad \forall s \geq 3, \quad i_j \in \{1, \ldots, d\}.
$$
\end{proof}

\begin{proof}[Proof of Theorem~\ref{sam:thm:SAM_SGD}] \label{sam:proof:SAM_SGD}
To prove this result, all we need to do is check the conditions in Theorem~\ref{app:thm:milstein_moment_matching}. As we apply Lemma~\ref{app:lem:small_noise_sde_moments}, we make the following choices:

\begin{itemize}
\item $b(x)=-\nabla f\left(x\right)$,
\item $\sigma(x) =\Sigma^{\text{SGD}}(X_t)^{\frac{1}{2}}$;
\end{itemize}
First of all, we notice that $\forall i = 1, \ldots, d$, it holds that

\begin{itemize}
\item $\mathbb{E} \bar{\Delta}_{i} \overset{\text{1. Lemma~\ref{sam:lemma:SAM_SGD}}}{=}-\partial_{e_i} f (x )\eta+\mathcal{O}\left(\eta^2\right)$;
\item $ \mathbb{E} \Delta_{i} \overset{\text{1. Lemma~\ref{app:lem:small_noise_sde_moments}}}{=}-\partial_{e_i} f (x )\eta+\mathcal{O}\left(\eta^2\right)$.
\end{itemize}
Therefore, we have that for some $K_1(x) \in G$

\begin{equation}\label{sam:eq:SAM_SGD_cond1}
\left|\mathbb{E} \Delta_{i}-\mathbb{E} \bar{\Delta}_{i}\right| \leq K_1(x) \eta^{2}, \quad \forall i = 1, \ldots, d.
\end{equation}
Additionally, we notice that $\forall i,j = 1, \ldots, d$, it holds that

\begin{itemize}
\item $ \mathbb{E} \bar{\Delta}_{i} \bar{\Delta}_{j} \overset{\text{2. Lemma~\ref{sam:lemma:SAM_SGD}}}{=}\partial_{e_i} f \partial_{e_j} f \eta^2+\Sigma^{\text{SGD}}_{(i j)} \eta^2 + \mathcal{O}\left(\eta^3\right)$;
\item $ \mathbb{E} \Delta_{i} \Delta_{j} \overset{\text{2. Lemma~\ref{app:lem:small_noise_sde_moments}}}{=}\partial_{e_i} f \partial_{e_j} f \eta^2+\Sigma^{\text{SGD}}_{(i j)} \eta^2 + \mathcal{O}\left(\eta^3\right)$.
\end{itemize}
Therefore, we have that for some $K_2(x) \in G$

\begin{equation}\label{sam:eq:SAM_SGD_cond2}
\left|\mathbb{E} \Delta_{i} \Delta_{j} - \mathbb{E} \bar{\Delta}_{i} \bar{\Delta}_{j}\right| \leq K_2(x) \eta^{2}, \quad \forall i,j = 1, \ldots, d
\end{equation}
Additionally, we notice that $\forall s \geq 3, \forall i_j \in \{1, \ldots,d \}$, it holds that

\begin{itemize}
\item $ \mathbb{E} \prod_{j=1}^s \bar{\Delta}_{i_j}\overset{\text{3. Lemma~\ref{sam:lemma:SAM_SGD}}}{=}\mathcal{O}\left(\eta^3\right)$;
\item $ \mathbb{E} \prod_{j=1}^s \Delta_{i_j}\overset{\text{3. Lemma~\ref{app:lem:small_noise_sde_moments}}}{=}\mathcal{O}\left(\eta^3\right)$.
\end{itemize}
Therefore, we have that for some $K_3(x) \in G$

\begin{equation}\label{sam:eq:SAM_SGD_cond3}
\left|\mathbb{E} \prod_{j=1}^s \Delta_{i_j}-\mathbb{E} \prod_{j=1}^s \bar{\Delta}_{i_j}\right| \leq K_3(x) \eta^{2}.
\end{equation}
Additionally, for some $K_4(x) \in G$, $\forall i_j \in \{1, \ldots,d \}$

\begin{equation} \label{sam:eq:SAM_SGD_cond4}
\mathbb{E} \prod_{j=1}^{ 3}\left|\bar{\Delta}_{\left(i_j\right)}\right| \overset{\text{3. Lemma~\ref{sam:lemma:SAM_SGD}}}{\leq}K_4(x) \eta^{2}.
\end{equation}
Finally, Eq.~\ref{sam:eq:SAM_SGD_cond1}, Eq.~\ref{sam:eq:SAM_SGD_cond2}, Eq.~\ref{sam:eq:SAM_SGD_cond3}, and Eq.~\ref{sam:eq:SAM_SGD_cond4} allow us to conclude the proof.

\end{proof}

\section{Random SAM}

Following \citet[Algorithm~2]{ujvary2022rethinking}, we define Random SAM (RSAM) as the following discrete algorithm

\begin{equation}\label{sam:eq:RSAM_Discr_Update}
x_{k+1}=x_k-\eta \mathbb{E}_{\epsilon \sim \mathcal{N}(0, \Sigma)} \nabla f \gamma_k\left(x_k+\epsilon\right).
\end{equation}
As a first attempt, we focus on the case where $\Sigma = \sigma^2 I_d$.

\subsection{Formal Derivation - RSAM} \label{sam:sec:formal_RSAM}
We will consider the stochastic process $ X_t \in \mathbb{R}^d $ defined by
\begin{equation}\label{sam:eq:RSAM_SDE}
dX_t = -\nabla \Tilde{f}^{\text{RSAM}}(X_t) d t + \sqrt{\eta}\left( \Sigma^{\text{SGD}}(X_t)+ \frac{\sigma^2}{2} \left( \tilde{\Sigma}(X_t) + \tilde{\Sigma}(X_t) ^{\top} \right) \right)^{\frac{1}{2}}dW_t
\end{equation}
where $$\Sigma^{\text{SGD}}(x):=\mathbb{E}\left[\left(\nabla f \left(x\right)-\nabla f_{\gamma}\left(x\right)\right)\left(\nabla f \left(x\right)-\nabla f_{\gamma}\left(x \right)\right)^T\right]
$$
is the usual covariance of SGD, while

\begin{equation} \label{sam:eq:RSAM_sigma_star}
\tilde{\Sigma}(x) :=\mathbb{E} \left[ \left( \nabla f\left(x\right) - \nabla f_{\gamma}\left(x\right) \right)\left(\mathbb{E} \left[ \nabla^3 f_{\gamma}(x) [I_d] \right] - \nabla^3 f_{\gamma}(x) [I_d] \right)^{\top} \right]
\end{equation}
and $$\Tilde{f}^{\text{RSAM}}(x):= f(x) + \frac{\sigma^2}{2} Tr(\nabla^2 f(x)).$$ In the following, we will use the notation

\begin{equation}\label{sam:eq:RSAM_Covariance}
\Sigma^{\text{RSAM}}(x):= \left( \Sigma^{\text{SGD}}(X_t)+ \frac{\sigma^2}{2}  \left( \tilde{\Sigma}(X_t) + \tilde{\Sigma}(X_t) ^{\top} \right) \right).
\end{equation}

\begin{mybox}{gray}
\begin{theorem}[Stochastic modified equations] \label{sam:thm:RSAM_SDE}
Let $0<\eta<1, T>0$ and set $N=\lfloor T / \eta\rfloor$. Let $ x_k \in \mathbb{R}^d, 0 \leq k \leq N$ denote a sequence of RSAM iterations defined by Eq.~\ref{sam:eq:RSAM_Discr_Update}. Additionally, let us take
\begin{equation}\label{sam:eq:RSAM_rho_theta_half}
\sigma = \mathcal{O}\left(\eta^{\frac{1}{3}}\right).
\end{equation}

Consider the stochastic process $X_t$ defined in Eq.~\ref{sam:eq:RSAM_SDE} and fix some test function $g \in G$ and suppose that $g$ and its partial derivatives up to order 6 belong to $G$.

Then, under Assumption~\ref{app:ass:regularity_f}, there exists a constant $ C>0 $ independent of $ \eta $ such that for all $ k=0,1, \ldots, N $, we have

$$
\left|\mathbb{E} g\left(X_{k \eta}\right)-\mathbb{E} g\left(x_k\right)\right| \leq C \eta^1 .
$$

That is, the SDE \eqref{sam:eq:RSAM_SDE} is an order $ 1 $ weak approximation of the RSAM iterations \eqref{sam:eq:RSAM_Discr_Update}.
\end{theorem}
\end{mybox}

\begin{mybox}{gray}
\begin{lemma} \label{sam:lemma:RSAM_SDE}
Under the assumptions of Theorem~\ref{sam:thm:RSAM_SDE}, let $ 0<\eta<1 $ and consider $ x_k, k \geq 0 $ satisfying the RSAM iterations \eqref{sam:eq:RSAM_Discr_Update}
$$
x_{k+1}=x_k-\eta \mathbb{E}_{\epsilon \sim \mathcal{N}(0, \Sigma)} \nabla f \gamma_k\left(x_k+\epsilon\right).
$$
where $\Sigma = \sigma^2 I_d$ and $ x_0=x \in \mathbb{R}^d $. From the definition the one-step difference $ \bar{\Delta}=x_1-x $, then we have

\begin{enumerate}
\item $ \mathbb{E} \bar{\Delta}_{i}=-\partial_{e_i} \Tilde{f}^{\text{RSAM}}(x) \eta +\mathcal{O}(\eta \sigma^3) \quad \forall i = 1, \ldots,d$.
\item $ \mathbb{E} \bar{\Delta}_{i} \bar{\Delta}_{j}=\partial_{e_i} \Tilde{f}^{\text{RSAM}}(x) \partial_{e_j} \Tilde{f}^{\text{RSAM}}(x) \eta^2 + \Sigma^{\text{RSAM}}_{(i j)} \eta^2 + \mathcal{O}\left(\eta^3 \right)\quad \forall i,j = 1, \ldots,d$.
\item $\mathbb{E} \prod_{j=1}^s \Bar{\Delta}_{i_j} =\mathcal{O}\left(\eta^3\right) \quad \forall s \geq 3, \quad i_j \in \{ 1, \ldots, d\}.$
\end{enumerate}
and all the functions above are evaluated at $ x $.
\end{lemma}
\end{mybox}

\begin{proof}[Proof of Lemma~\ref{sam:lemma:RSAM_SDE}]

We perform a Taylor expansion of $\partial_i f(\cdot)$ around $x_k$
$$
\begin{aligned}
x_{k+1}^i=x_k^i - \mathbb{E}_{\epsilon \sim \mathcal{N}(0, \Sigma)}\left[ \eta \partial_i f\left(x_k\right)-\eta \sum_j \partial_{i j}^2 f\left(x_k\right) \epsilon_k^j - \frac{\eta}{2} \sum_{j, l} \partial_{i j l}^3 f\left(x_k\right) \epsilon_k^j \epsilon_k^l+\mathcal{O}\left(\eta\left\|\epsilon_k\right\|^3\right) \right],
\end{aligned}
$$
and we notice that the term $\frac{\eta}{2} \sum_{j, l} \partial_{i j l}^3 f\left(x_k\right) \epsilon_k^j \epsilon_k^l$ is equal to $\frac{\eta}{2} \partial_i \sum_{j l} \partial_{j l}^2 f\left(x_k\right) \epsilon_k^j \epsilon_k^l$ due to Clairaut's theorem (assuming that $f$ has continuous fourth-order partial derivatives). By exploiting that $\epsilon_k$ has mean zero and covariance $\sigma^2 I_d$, we have that
$$
\mathbb{E}\left[x_{k+1} - x_k\right]=-\eta \nabla \tilde{f}^{\text{RSAM}}\left(x_k\right)+\mathcal{O}\left(\eta \mathbb{E}\left[\left\|\epsilon_k\right\|^3\right]\right) = -\eta \nabla \tilde{f}^{\text{RSAM}}\left(x_k\right)+\mathcal{O}\left(\eta\sigma^3\right),
$$
where the modified loss $\Tilde{f}^{\text{RSAM}}$ is given by
$$
\Tilde{f}^{\text{RSAM}}(x):=f(z)+\frac{\sigma^2}{2} \operatorname{Tr}\left(\nabla^2 f(x)\right).
$$
Therefore, using \eqref{sam:eq:RSAM_rho_theta_half}, we have that $\forall i = 1, \ldots,d$

\begin{equation} \label{sam:eq:RSAM_Estim_Rewritten_3}
\mathbb{E} \bar{\Delta}_{i} = -\partial_{e_i} \Tilde{f}^{\text{RSAM}}(x) \eta + \mathcal{O}\left(\eta^2 \right).
\end{equation}
Additionally, we have that

\begin{align}
 \mathbb{E} \bar{\Delta}_{i} \bar{\Delta}_{j} = \partial_{e_i} \Tilde{f}^{\text{RSAM}} \partial_{e_j} \Tilde{f}^{\text{RSAM}} \eta^2+\text{Cov}(\bar{\Delta}_{i}, \bar{\Delta}_{j}) + \mathcal{O}\left(\eta^3\right)\quad \forall i,j = 1, \ldots,d. \label{sam:eq:RSAM_Cov_final_step}
\end{align}
Let us now recall the expression \eqref{sam:eq:RSAM_sigma_star} of $\tilde{\Sigma}$ and the expression \eqref{sam:eq:RSAM_Covariance} of $\Sigma^{\text{RSAM}}$. Then, we automatically have that

\begin{equation}
 \text{Cov}(\bar{\Delta}_{i}, \bar{\Delta}_{j}) =\eta^2 \left( \Sigma^{\text{SGD}}_{i,j}(x) + \frac{\sigma^2}{2} \left[ \tilde{\Sigma}_{i,j}(x)+ \tilde{\Sigma}_{i,j}(x)^{\top} \right] + \mathcal{O}(\sigma^3) \right) = \eta^2 \Sigma^{\text{RSAM}}_{i,j}(x) +\mathcal{O}(\eta^2 \sigma^3)
\end{equation}
Therefore, remembering Eq.~\ref{sam:eq:RSAM_Cov_final_step} and Eq.~\ref{sam:eq:RSAM_rho_theta_half} we have

\begin{equation}
\mathbb{E} \bar{\Delta}_{i} \bar{\Delta}_{j} =\partial_{e_i} \Tilde{f}^{\text{RSAM}} \partial_{e_j} \Tilde{f}^{\text{RSAM}} \eta^2+ \Sigma^{\text{SAM}}_{i,j} \eta^2 + \mathcal{O}\left(\eta^3 \right), \quad \forall i,j = 1, \ldots,d
\end{equation}
Finally, with analogous considerations, it is obvious that under our assumptions

$$
\mathbb{E} \prod_{j=1}^s \bar{\Delta}_{i_j}= \mathcal{O}\left(\eta^s\right) \quad \forall s \geq 3, \quad i_j \in \{1, \ldots, d\}
$$
which in particular implies that
$$
\mathbb{E} \prod_{j=1}^3 \bar{\Delta}_{i_j}= \mathcal{O}\left(\eta^3\right), \quad i_j \in \{1, \ldots, d\}.
$$

\end{proof}

\begin{proof}[Proof of Theorem~\ref{sam:thm:RSAM_SDE}] 
\label{sam:proof:RSAM_SDE}
To prove this result, all we need to do is check the conditions in Theorem~\ref{app:thm:milstein_moment_matching}. As we apply Lemma~\ref{app:lem:small_noise_sde_moments}, we make the following choices:

\begin{itemize}
\item $b(x)=-\nabla \Tilde{f}^{\text{RSAM}}\left(x\right)$;
\item $\sigma(x) =\Sigma^{\text{RSAM}}(x)^{\frac{1}{2}}$.
\end{itemize}
First of all, we notice that $\forall i = 1, \ldots, d$, it holds that

\begin{itemize}
\item $\mathbb{E} \bar{\Delta}_{i} \overset{\text{1. Lemma~\ref{sam:lemma:RSAM_SDE}}}{=}-\partial_{e_i} \Tilde{f}^{\text{RSAM}}(x)\eta+ \mathcal{O}(\eta^2)$;
\item $ \mathbb{E} \Delta_{i} \overset{\text{1. Lemma~\ref{app:lem:small_noise_sde_moments}}}{=} -\partial_{e_i} \Tilde{f}^{\text{RSAM}}(x)\eta +\mathcal{O}\left(\eta^2\right)$.
\end{itemize}
Therefore, we have that for some $K_1(x) \in G$

\begin{equation}\label{sam:eq:RSAM_cond1}
\left|\mathbb{E} \Delta_{i}-\mathbb{E} \bar{\Delta}_{i}\right| \leq K_1(x) \eta^{2}, \quad \forall i = 1, \ldots,d.
\end{equation}
Additionally, we notice that $\forall i,j = 1, \ldots, d$, it holds that

\begin{itemize}
\item $ \mathbb{E} \bar{\Delta}_{i} \bar{\Delta}_{j} \overset{\text{2. Lemma~\ref{sam:lemma:RSAM_SDE}}}{=}\partial_{e_i} \Tilde{f}^{\text{RSAM}} \partial_{e_j} \Tilde{f}^{\text{RSAM}} \eta^2+ \Sigma^{\text{RSAM}}_{i,j} \eta^2 + \mathcal{O}\left(\eta^3 \right)$;
\item $ \mathbb{E} \Delta_{i} \Delta_{j} \overset{\text{2. Lemma~\ref{app:lem:small_noise_sde_moments}}}{=}\partial_{e_i} \Tilde{f}^{\text{RSAM}} \partial_{e_j} \Tilde{f}^{\text{RSAM}} \eta^2+ \Sigma^{\text{RSAM}}_{i,j} \eta^2 + \mathcal{O}\left(\eta^3 \right)$.
\end{itemize}
Therefore, we have that for some $K_2(x) \in G$

\begin{equation}\label{sam:eq:RSAM_cond2}
\left|\mathbb{E} \Delta_{i} \Delta_{j} - \mathbb{E} \bar{\Delta}_{i} \bar{\Delta}_{j}\right| \leq K_2(x) \eta^{2}, \quad \forall i,j = 1, \ldots, d
\end{equation}
Additionally, we notice that $\forall s \geq 3, \forall i_j \in \{1, \ldots, d \}$, it holds that

\begin{itemize}
\item $ \mathbb{E} \prod_{j=1}^s \bar{\Delta}_{i_j}\overset{\text{3. Lemma~\ref{sam:lemma:RSAM_SDE}}}{=}\mathcal{O}\left(\eta^3\right)$;
\item $ \mathbb{E} \prod_{j=1}^s \Delta_{i_j}\overset{\text{3. Lemma~\ref{app:lem:small_noise_sde_moments}}}{=}\mathcal{O}\left(\eta^3\right)$.
\end{itemize}
Therefore, we have that for some $K_3(x) \in G$

\begin{equation}\label{sam:eq:RSAM_cond3}
\left|\mathbb{E} \prod_{j=1}^s \Delta_{i_j}-\mathbb{E} \prod_{j=1}^s \bar{\Delta}_{i_j}\right| \leq K_3(x) \eta^{2}.
\end{equation}
Additionally, for some $K_4(x) \in G$, $\forall i_j \in \{1, \ldots, d \}$

\begin{equation} \label{sam:eq:RSAM_cond4}
\mathbb{E} \prod_{j=1}^{ 3}\left|\bar{\Delta}_{\left(i_j\right)}\right| \overset{\text{3. Lemma~\ref{sam:lemma:RSAM_SDE}}}{\leq}K_4(x) \eta^{2}.
\end{equation}
Finally, Eq.~\ref{sam:eq:RSAM_cond1}, Eq.~\ref{sam:eq:RSAM_cond2}, Eq.~\ref{sam:eq:RSAM_cond3}, and Eq.~\ref{sam:eq:RSAM_cond4} allow us to conclude the proof.

\end{proof}

\section{Convergence Analysis: Quadratic Loss}

\subsection{ODE USAM}

Let us study the quadratic loss function $f(x) = x^{\top}H x$ where $H$ is a diagonal matrix of eigenvalues $(\lambda_1, \dots, \lambda_d)$ such that $\lambda_1 \geq \lambda_2 \geq \dots \geq \lambda_d$. Under the dynamics of the ODE of USAM, we have that

\begin{equation}
dX_t= -H \left( X_t + \rho H X_t\right) dt = -H \left( I_d + \rho H \right)X_tdt,
\end{equation}
which, for the single component gives us the following dynamics

\begin{equation}
dX^{j}_t = - \lambda_j(1 + \rho \lambda_j) X^{j}_tdt
\end{equation}
whose solution is

\begin{equation}
X^{j}_t = X^{j}_0 e^{-\lambda_j (1 + \rho \lambda_j)t}.
\end{equation}

\begin{mybox}{gray}
\begin{lemma}\label{sam:lemma:USAM_Quad_PSD}
For all $\rho>0$, if all the eigenvalues of $H$ are positive, then
\begin{equation}
X^{j}_t \overset{t \rightarrow \infty}{\rightarrow} 0, \quad \forall j \in \{1, \dots, d \}
\end{equation}
\end{lemma}
\end{mybox}

\begin{proof}[Proof of Lemma~\ref{sam:lemma:USAM_Quad_PSD}]
For each $j \in \{1, \cdots, d \}$, we have that $$X^{j}_{t} = X^{j}_{0} e^{-\lambda_j(1+\rho\lambda_j)}.$$ Therefore, since the exponent is always negative, $X^{j}_{t} \rightarrow 0$ as $t \rightarrow \infty$.

\end{proof}

\begin{mybox}{gray}
\begin{lemma}\label{sam:lemma:USAM_Quad_Ind}
Let $H$ have at least one strictly negative eigenvalue and let $\lambda_{*}$ be the largest negative eigenvalue of $H$. Then, for all $\rho > -\frac{1}{\lambda_{*}}$,
\begin{equation}
X^{j}_t \overset{t \rightarrow \infty}{\rightarrow} 0, \quad \forall j \in \{1, \dots, d \}.
\end{equation}
\end{lemma}
\end{mybox}

\begin{proof}[Proof of Lemma~\ref{sam:lemma:USAM_Quad_Ind}]
For each $j \in \{1, \cdots, d \}$, we have that $$X^{j}_{t} = X^{j}_{0} e^{-\lambda_j(1+\rho\lambda_j)}.$$ Therefore, if $\lambda_j>0$, the exponent is always negative for each value of $\rho>0$. Therefore, $X^{j}_{t} \rightarrow 0$ as $t \rightarrow \infty$. Differently, if $\lambda_j <0$, the exponent $-\lambda_j(1+\rho\lambda_j)$ is negative only if $\rho > -\frac{1}{\lambda_{*}}$ where $\lambda_{*}$ is the largest negative eigenvalue of $H$. Therefore, if$\rho > -\frac{1}{\lambda_{*}}$, $X^{j}_{0} \rightarrow 0$ if $t \rightarrow \infty$.

\end{proof}

\subsection{SDE USAM - Stationary Distribution}

Let us consider the noisy quadratic model $f(x) = \frac{1}{2} x^\top H x$, where $H$ is a symmetric matrix. Then, based on Theorem~\ref{sam:thm:USAM_SDE} in the case where $\Sigma(x) = \varsigma I_d$, the corresponding SDE is give by

\begin{equation} \label{sam:eq:SDE_USAM_Quad}
 dX_t = -H\left(I_d + \rho H\right)X_t dt + \left[(I_d+\rho H)\sqrt{\eta}\varsigma \right] dW_t. 
\end{equation}

\begin{mybox}{gray}
\begin{theorem}[Stationary distribution - PSD Case.] \label{sam:thm:USAM_stat_distr_quad_PSD}
For any $\rho>0$, the stationary distribution of Eq.~\ref{sam:eq:SDE_USAM_Quad} is

\begin{align}
P \left(x, \infty \mid \rho \right) = \sqrt{\frac{\lambda_i}{\pi \eta \varsigma^2 } \frac{1}{1 + \rho \lambda_i}} \exp \left[-\frac{\lambda_i}{\eta \varsigma^2 } \frac{1}{1 + \rho \lambda_i} x^2\right]
\end{align}

where $(\lambda_1,\dots,\lambda_d)$ are the eigenvalues of $H$ and $\lambda_i>0, \forall i \in \{ 1, \cdots, d \}$.
\end{theorem}
\end{mybox}

More interestingly, if $\rho$ is too large, this same conclusion holds even for a saddle point.

\begin{mybox}{gray}
\begin{theorem}[Stationary distribution - Indefinite Case.] \label{sam:thm:USAM_stat_distr_quad_Indef}
Let $(\lambda_1,\dots,\lambda_d)$ are the eigenvalues of $H$ such that there exists at least one which is strictly negative. If $\rho > -\frac{1}{\lambda_{*}}$ where $\lambda_{*}$ is the largest negative eigenvalue of H, then the stationary distribution of Eq.~\ref{sam:eq:SDE_USAM_Quad} is

\begin{align}
P \left(x, \infty \mid \rho \right) = \sqrt{\frac{\lambda_i}{\pi \eta \varsigma^2 } \frac{1}{1 + \rho \lambda_i}} \exp \left[-\frac{\lambda_i}{\eta \varsigma^2 } \frac{1}{1 + \rho \lambda_i} x^2\right]
\end{align}
\end{theorem}
\end{mybox}

\begin{proof}[Proof of Theorem~\ref{sam:thm:USAM_stat_distr_quad_PSD}]
Note that Eq.~\ref{sam:eq:SDE_USAM_Quad} is a linear SDE, and that drift and diffusion matrices are co-diagonalizable: Let $H = U \Lambda U^\top$ be one eigenvalue decomposition of $H$, with $\Lambda = \text{diag}(\lambda_1,\dots,\lambda_d)$. If we plug this in, we get $$dX_t = -U\left(\Lambda + \rho \Lambda^2\right)U^\top X_t dt + U\left[(I_d+\rho \Lambda)\sqrt{\eta}\varsigma \right]U^\top dW_t.$$ Let us multiply the LHS with $U^\top$, then
$$d(U^\top X_t) = -\left(\Lambda + \rho \Lambda^2\right)(U^\top X_t) dt + \left[(I_d+\rho \Lambda)\sqrt{\eta}\varsigma \right]U^\top dW_t.$$
Finally, note that $U^\top dW_t = dW_t$ in law, so we can write
$$d(U^\top X_t) = -\left(\Lambda + \rho \Lambda^2\right)(U^\top X_t) dt + \left[(I_d+\rho \Lambda)\sqrt{\eta}\varsigma \right] dW_t.$$
This means that the coordinates of the vector $Y =U^\top X$ evolve independently
$$dY_t = -\left(\Lambda + \rho \Lambda^2\right)Y_t dt + \left[(I_d+\rho \Lambda)\sqrt{\eta}\varsigma \right] dW_t,$$
since $\Lambda$ is diagonal. Therefore for the $i$-th component $Y_i$ we can write

\begin{equation}\label{sam:eq:USAM_OU}
dY_{i,t} = -\left(\lambda_i + \rho \lambda_i^2\right)Y_{i,t} dt + \left[(1+\rho \lambda_i)\sqrt{\eta}\varsigma \right] dW_{i,t}.
\end{equation}

Note that this is a simple one-dimensional Ornstein–Uhlenbeck process $dY_t = -\theta Y_t dt + \sigma dW_t$~($\theta>0,\sigma \neq 0$) with parameters
\begin{equation}
\theta = \lambda_i \left( 1 + \rho \lambda_i\right)>0\quad \text{and} \quad \sigma = (1+\rho \lambda_i)\sqrt{\eta}\varsigma>0
\end{equation}
Therefore, from Section 4.4.4 of \citep{gardiner1985handbook}, we get that

\begin{equation}
\E[Y_t] = e^{-\theta t}Y_0,\quad \text{Var}(Y_t) = \frac{\sigma^2}{2\theta}(1 - e^{-2\theta t}).
\end{equation}
In our case we have that
\begin{equation}
\E[Y_t] = e^{-\theta t}Y_0 \rightarrow 0 \quad \text{and} \quad\text{Var}(Y_t) = \frac{\sigma^2}{2\theta}(1 - e^{-2\theta t}) \rightarrow \frac{\sigma^2}{2\theta} = \frac{\eta \varsigma^2 }{2 \lambda_i}(1 + \rho \lambda_i).
\end{equation}
Additionally, using the Fokker–Planck equation, see Section 5.3 of \citep{risken1996fokker}, we have the following formula for the stationary distribution of each eigendirection. Indeed, let us recall that for $D := \frac{\sigma^2}{2}$, the probability density function is

\begin{equation}
P\left(x, t \mid x^{\prime}, t^{\prime}, \rho \right)=\sqrt{\frac{\theta}{2 \pi D\left(1-e^{-2 \theta\left(t-t^{\prime}\right)}\right)}} \exp \left[-\frac{\theta}{2 D} \frac{\left(x-x^{\prime} e^{-\theta\left(t-t^{\prime}\right)}\right)^2}{1-e^{-2 \theta\left(t-t^{\prime}\right)}}\right].
\end{equation}
Therefore, the stationary distribution is

\begin{align}
P \left(x, \infty \mid \rho \right) & =\sqrt{\frac{\theta}{2 \pi D}} \exp \left[-\frac{\theta }{2 D} x^2\right] \nonumber \\
& = \sqrt{\frac{\theta}{\pi \sigma^2}} \exp \left[-\frac{\theta }{\sigma^2} x^2\right] \nonumber \\
& = \sqrt{\frac{\lambda_i}{\pi \eta \varsigma^2 } \frac{1}{1 + \rho \lambda_i}} \exp \left[-\frac{\lambda_i}{\eta \varsigma^2 } \frac{1}{1 + \rho \lambda_i} x^2\right].
\end{align}
To conclude,
\begin{equation}
Y_{i,\infty}\sim\mathcal{N}\left(0,\frac{\eta \varsigma^2 }{\lambda_i}(1 + \rho \lambda_i)\right).
\end{equation}
Since all of the eigenvalues are positive, this distribution has more variance than SGD on each direction.
\end{proof} 
Since the proof of Theorem~\ref{sam:thm:USAM_stat_distr_quad_Indef} is perfectly similar to that of Theorem~\ref{sam:thm:USAM_stat_distr_quad_PSD}, we skip it. Additionally, a very analogous result holds true even if all the eigenvalues are strictly negative and thus the quadratic has a single maximum as a critical point. From these results, we understand that under certain circumstances, USAM might be attracted not only by the minimum but possibly also by a saddle or a maximum. This is fully consistent with the results derived for the ODE of USAM in Lemma~\ref{sam:lemma:USAM_Quad_PSD} and Lemma~\ref{sam:lemma:USAM_Quad_Ind}.

\begin{mybox}{gray}
\begin{remark}[Suboptimality under the Stationary Distribution -- comparison to SGD]\label{sam:observation:subopt}

In the special case where the stochastic process has reached stationarity, one can approximate the loss landscape with a quadratic loss~\citep{jastrzkebski2017three}. By further assuming that $\Sigma^{SGD}(x) = H$ \citep{sagun2018empirical,zhu2019anisotropic}, Theorem~\ref{sam:thm:USAM_SDE} implies that for USAM
\begin{equation} \label{sam:eq:SDE_USAM_Quad_New}
 dX_t = -H\left(I_d + \rho H\right)X_t dt + \left[(I_d+\rho H)\sqrt{\eta} \sqrt{H} \right] dW_t. 
\end{equation}
Up to a change of variable, we assume $H$ to be diagonal and therefore
\begin{align}
\label{sam:eq:USAM_Suboptimality}
    \E_{USAM} \left[f\right]
    &= \frac{1}{2} \sum_{i=1}^{d} \lambda_i \E [X_i^2]
     = \frac{\eta}{4} \sum_{i=1}^{d} \lambda_i (1 + \rho \lambda_i)^2 \nonumber\\
    &= \frac{\eta}{4} \left( Tr(H) + 2 \rho Tr(H^2) + \rho^2 Tr(H^3)\right)
    \gg \E_{SGD} \left[f\right],
\end{align}
where subscripts indicate that $f$ is being optimized with SGD and USAM, respectively.

Regarding DNSAM, Theorem~\ref{sam:thm:DNSAM_SDE} implies that

\begin{equation}
dX_t = -H \left( I_d + \frac{\rho H}{\lVert H X_t \rVert} \right)X_t dt + \sqrt{\eta} \sqrt{H} \left( I_d + \frac{\rho H}{\lVert H X_t \rVert} \right)dW_t.
\end{equation}
Therefore, we argue that DNSAM has to have a suboptimality with respect to SGD which is even larger than that of USAM. Intuitively, when $\lVert H X_t \rVert<1$, the variance of DNSAM is larger than that of USAM. Therefore, its suboptimality has to be larger as well. Finally, the behavior of SAM is close to that of DNSAM, but less pronounced because the denominator can never get too close to $0$ due to the noise injection.

\end{remark}
\end{mybox}

\subsection{ODE SAM}

W.l.o.g, we take $H$ to be diagonal and if it has negative eigenvalues, we denote the largest negative eigenvalue with $\lambda_{*}$. Let us recall that the ODE of SAM for the quadratic loss is given by

\begin{equation}\label{sam:eq:SAM_ODE_Quad}
dX_t = -H \left( I_d + \frac{\rho H}{\lVert H X_t \rVert} \right)X_tdt
\end{equation}

\begin{mybox}{gray}
\begin{lemma} \label{sam:lemma:SAM_ODE_Converg}
For all $\rho>0$, if $H$ is PSD, the origin is (locally) asymptotically stable. Additionally, if $H$ is not PSD, if $\lVert H X_t \rVert \leq-\rho \lambda_{*}$, then the origin is still (locally) asymptotically stable.
\end{lemma}
\end{mybox}

\begin{proof}[Proof of Lemma~\ref{sam:lemma:SAM_ODE_Converg}]
Let $V(x):= \frac{x^{\top} K x}{2}$ be the Lyapunov function, where $K$ is a diagonal matrix with positive eigenvalues $\left(k_1, \cdots, k_d \right)$. Therefore, we have

\begin{equation}
V(X_t) = \frac{1}{2} \sum_{i=1}^{d} k_i \left(X_t^{i}\right)^2>0
\end{equation}
and
\begin{equation}
\Dot{V}(X_t) = \sum_{i=1}^{d} k_i X_t^{i}\Dot{X}_t^{i} = \sum_{i=1}^{d} k_i (-\lambda_i) \left( 1 + \frac{\rho \lambda_i}{\lVert H X_t \rVert} \right)X_t^{i}X_t^{i}dt = - \sum_{i=1}^{d} k_i \lambda_i \left( 1 + \frac{\rho \lambda_i}{\lVert H X_t \rVert} \right)\left(X_t^{i}\right)^2 dt.
\end{equation}
Let us analyze the terms $$k_i \lambda_i \left( 1 + \frac{\rho \lambda_i}{\lVert H X_t \rVert} \right)\left(X_t^{i}\right)^2.$$ When $\lambda_i>0$, these quantities are all positive and the proof is concluded. However, if there exists $\lambda_i<0$, these quantities are positive only if $\left( 1 + \frac{\rho \lambda_i}{\lVert H X_t \rVert} \right) \leq 0$, that is if $\lVert H X_t \rVert \leq -\rho \lambda_i$. Therefore, a sufficient condition for $\Dot{V}(X_t) \leq 0$ is that
$$\lVert H X_t \rVert\leq-\rho \lambda_i, \quad \forall i \text{ s.t. } \lambda_i<0.$$
Based on \citet[Theorem~1.1]{mao2007stochastic}, we conclude that if $\lVert H X_t \rVert \leq-\rho$ where $\lambda_{*}$ is the largest negative eigenvalue of H, $V(X_t)>0$ and $\Dot{V}(X_t) \leq 0$, and that therefore the dynamics of $X_t$ is bounded inside this compact set and cannot diverge.
\end{proof}
From this result, we understand that the dynamics of the ODE of USAM might converge to a saddle or even a maximum if it gets too close to it.

\subsection{SDE DNSAM}

W.l.o.g, we take $H$ to be diagonal and if it has negative eigenvalues, we denote the largest negative eigenvalue with $\lambda_{*}$. Based on Eq.~\ref{sam:eq:SDE_SAM_Quad} and in the case where $\Sigma^{\text{SGD}}=\varsigma^2 I_d$, the SDE of DNSAM for the quadratic loss is given by

\begin{equation}\label{sam:eq:SDE_SAM_Quad}
dX_t = -H \left( I_d + \frac{\rho H}{\lVert H X_t \rVert} \right)X_t dt + \sqrt{\eta} \varsigma \left( I_d + \frac{\rho H}{\lVert H X_t \rVert} \right)dW_t
\end{equation}

\begin{mybox}{gray}
\begin{remark}
\label{sam:lemma:SAM_SDE_Converg}
For all $\rho>0$, there exists an $\epsilon>0$ such that if $\lVert H X_t \rVert \in \left( \epsilon, -\rho \lambda_{*} \right) $, the dynamics of $X_t$ is attracted towards the origin. If the eigenvalues are all positive, the condition is $\lVert H X_t \rVert \in \left( \epsilon, \infty \right)$. On the contrary, if $\lVert H X_t \rVert<\epsilon$, then the dynamics is pushed away from the origin.
\end{remark}
\end{mybox}

\begin{proof}[Formal calculations to support Observation~\ref{sam:lemma:SAM_SDE_Converg}]
Let $V(t,x):= e^{-t} \frac{x^{\top} K x}{2}$ be the Lyapunov function, where $K$ is a diagonal matrix with strictly positive eigenvalues $\left(h_1, \cdots, h_d \right)$. Therefore, we have

\begin{equation}
V(X_t) = e^{-t} \frac{1}{2} \sum_{i=1}^{d} k_i \left(X_t^{i}\right)^2>0
\end{equation}
and
\begin{align}
LV(t, X_t) & = -e^{-t} \frac{1}{2} \sum_{i=1}^{d} k_i \left(X_t^{i}\right)^2 + e^{-t} \sum_{i=1}^{d} k_i (-\lambda_i) \left( 1 + \frac{\rho \lambda_i}{\lVert H X_t \rVert} \right)\left(X_t^{i}\right)^2 + e^{-t} \frac{\eta \varsigma^2}{2}\sum_{i=1}^{d} k_i\left( 1 + \frac{\rho \lambda_i}{\lVert H X_t \rVert} \right)^2 \nonumber \\
& =-e^{-t} \left( \frac{1}{2} \sum_{i=1}^{d} k_i \left(X_t^{i}\right)^2 + \sum_{i=1}^{d} k_i \lambda_i \left( 1 + \frac{\rho \lambda_i}{\lVert H X_t \rVert} \right)\left(X_t^{i}\right)^2 - \frac{\eta \varsigma^2}{2}\sum_{i=1}^{d} k_i\left( 1 + \frac{\rho \lambda_i}{\lVert H X_t \rVert} \right)^2\right)
\end{align}
Let us analyze the terms $$k_i \lambda_i \left( 1 + \frac{\rho \lambda_i}{\lVert H X_t \rVert} \right)\left(X_t^{i}\right)^2.$$ When $\lambda_i>0$, these quantities are all positive. When $\lambda_i<0$, these quantities are positive only if $\left( 1 + \frac{\rho \lambda_i}{\lVert H X_t \rVert} \right) \leq 0$, that is if $\lVert H X_t \rVert \leq -\rho \lambda_i$. Let us now assume that $$\lVert H X_t \rVert\leq-\rho \lambda_i, \quad \forall i \text{ s.t. } \lambda_i<0.$$ that is, $\lVert H X_t \rVert \leq-\rho \lambda_{*}$ such that $\lambda_{*}$. Then, we observe that

\begin{itemize}
\item If $\lVert H X_t \rVert \rightarrow 0$, $LV(t, X_t)\geq 0$
\item If $\varsigma$ is small enough, for $\lVert H X_t \rVert \approx -\rho \lambda_{*}$, $LV(t, X_t)\leq 0$
\end{itemize}
Given that all functions and functionals involved are continuous, there exists $\epsilon>0$ such that

\begin{itemize}
\item If $\lVert H X_t \rVert < \epsilon$, $LV(t, X_t)\geq 0$
\item If $\varsigma$ is small enough, for $\lVert H X_t \rVert \in (\epsilon, -\rho \lambda_{*})$, $LV(t, X_t)\leq 0$
\end{itemize}

\end{proof}
Based on \citet[Theorem~2.2]{mao2007stochastic}, we understand that if the dynamics is sufficiently close to the origin, it gets pulled towards it, but if it gets too close, it gets repelled from it. If there is no negative eigenvalue, the same happens, but the dynamics can never get close to the minimum.

\section{Experiments}\label{sam:appendix:Exper}

In this section, we provide additional details regarding the validation that the SDEs we proposed indeed weakly approximate the respective algorithms. We do so on a quadratic landscape, on a classification task with a deep linear model, a binary classification task with a deep nonlinear model, and a gregression task with a teacher-student model. Since our SDEs prescribe the calculation of the Hessian of the whole neural network at each iteration step, this precludes us from testing our theory on large-scale models.

\subsection{SDE Validation} \label{sam:appendix:validation}

\paragraph{Quadratic.} In this paragraph, we provide the details of the Quadratic experiment. We optimize the loss function $f(x) = \frac{1}{2} x^{\top} H x$ of dimension $d=20$. The Hessian $H$ is a random SPD matrix generated using the standard Gaussian matrix $A \in \mathbb{R}^{d \times 2 d}$ as $H=A A^{\top} /(2 d)$. The noise used to perturb the gradients is $Z \sim \mathcal{N}(0, \Sigma)$ where $\Sigma = \sigma I_d$ and $\sigma = 0.01$. We use $\eta = 0.01$, $\rho \in \{0.001, 0.01, 0.1, 0.5\}$. The results are averaged over $3$ experiments.

\paragraph{Deep Linear Classification.} In this paragraph, we provide the details of the Deep Linear Classification experiment. This is a classification task on the Iris Database \citep{Dua:2019}. The model is a Linear MLP with 1 hidden layer with a width equal to the number of features and we optimize the cross-entropy loss function. The noise used to perturb the gradients is $Z \sim \mathcal{N}(0, \Sigma)$ where $\Sigma = \sigma I_d$ and $\sigma = 0.01$. We use $\eta = 0.01$, $\rho \in \{0.001, 0.01, 0.1, 0.2\}$. The results are averaged over $3$ experiments.

\paragraph{Deep Nonlinear Classification.} In this paragraph, we provide the details of the Deep Nonlinear Classification experiment. This is a binary classification task on the Breast Cancer Database \citep{Dua:2019}. The model is a Nonlinear MLP with 1 hidden layer with a width equal to the number of features, sigmoid activation function, and we optimize the $\ell^2$-regularized logistic loss  with parameter $\lambda = 0.1$. The noise used to perturb the gradients is $Z \sim \mathcal{N}(0, \Sigma)$ where $\Sigma = \sigma I_d$ and $\sigma = 0.01$. We use $\eta = 0.01$, $\rho \in \{0.001, 0.01, 0.1, 0.5\}$. The results are averaged over $3$ experiments.

\paragraph{Deep Teacher-Student Model.} In this paragraph, we provide the details of the Teacher-Student experiment. This is a regression task where the database is generated by the Teacher model based on random inputs in $\mathbb{R}^5$ and output in $\mathbb{R}$. The Teacher model is a deep linear MLP with $20$ hidden layers with $10$ nodes, while the Student is a deep nonlinear MLP with $20$ hidden layers and $10$ nodes. We optimize the MSE loss. The noise used to perturb the gradients is $Z \sim \mathcal{N}(0, \Sigma)$ where $\Sigma = \sigma I_d$ and $\sigma = 0.001$. We use $\eta = 0.001$, $\rho \in \{0.0001, 0.001, 0.03, 0.05\}$. The results are averaged over $3$ experiments.

\subsubsection{Importance of the Additional Noise.} \label{sam:appendix:ImportanceCovariance}

In this section, we empirically test the importance of using the correct diffusion terms the USAM SDE Eq.~\ref{sam:eq:USAM_SDE_Simplified_Insights} and the DNSAM SDE Eq.~\ref{sam:eq:DNSAM_SDE_Insights}. Let us introduce two new SDEs where the diffusion term is the one of the SGD SDE in Eq.~\ref{sam:eq:SGD_Equation_Insights} rather than that from the correct SDEs:

\begin{equation}\label{sam:eq:USAM_SDE_NO_COV}
  dX_t = -\nabla \Tilde{f}^{\text{USAM}}(X_t) d t + \sqrt{\eta\left( \Sigma^{\text{SGD}}(X_t)\right)}dW_t, \quad \text{where} \quad  \Tilde{f}^{\text{USAM}}(x):= f(x) + \frac{\rho}{2} \lVert \nabla f(x) \rVert^2_2.
\end{equation}

\begin{equation}\label{sam:eq:DNSAM_SDE_NO_COV}
  dX_t = -\nabla \Tilde{f}^{\text{DNSAM}}(X_t) d t + \sqrt{\eta\left( \Sigma^{\text{SGD}}(X_t)\right)}dW_t, \quad \text{where} \quad \Tilde{f}^{\text{DNSAM}}(x):= f(x) + \rho \lVert \nabla f(x) \rVert_2.
\end{equation}

\begin{figure}%
    \centering
    \subfloat{{\includegraphics[width=0.24\linewidth]{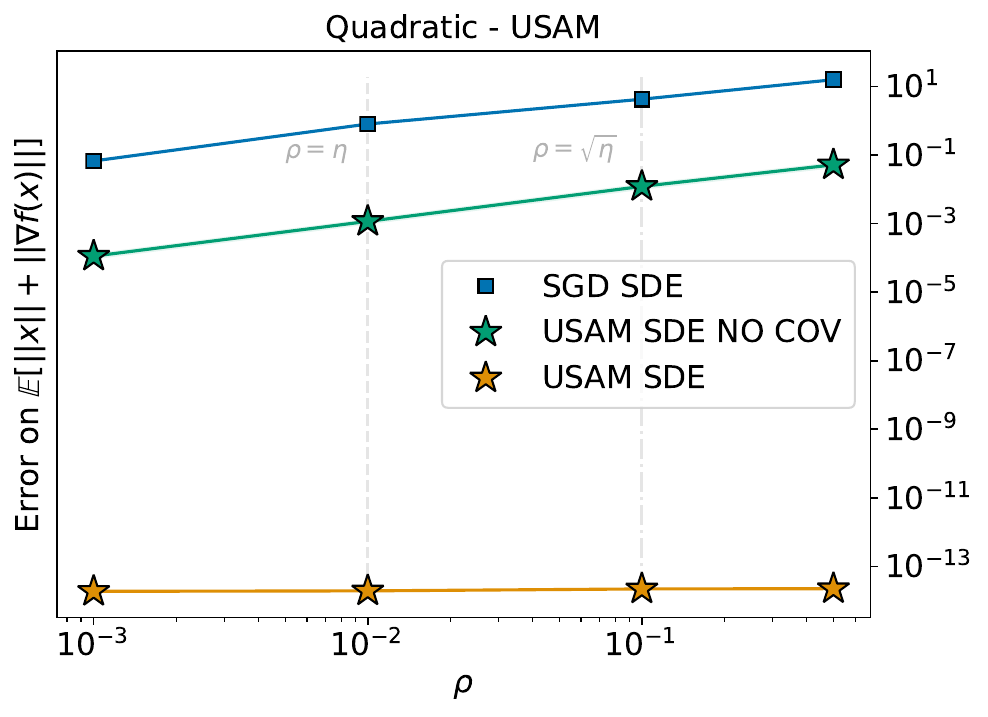} }}%
    \subfloat{{\includegraphics[width=0.24\linewidth]{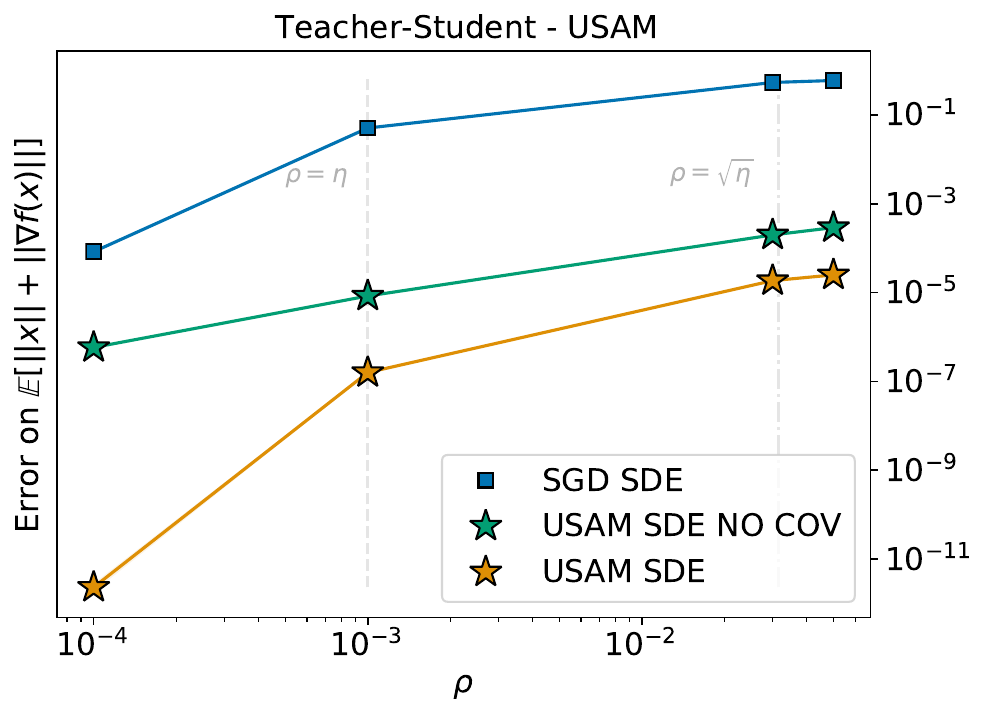} }}
    \subfloat{{\includegraphics[width=0.24\linewidth]{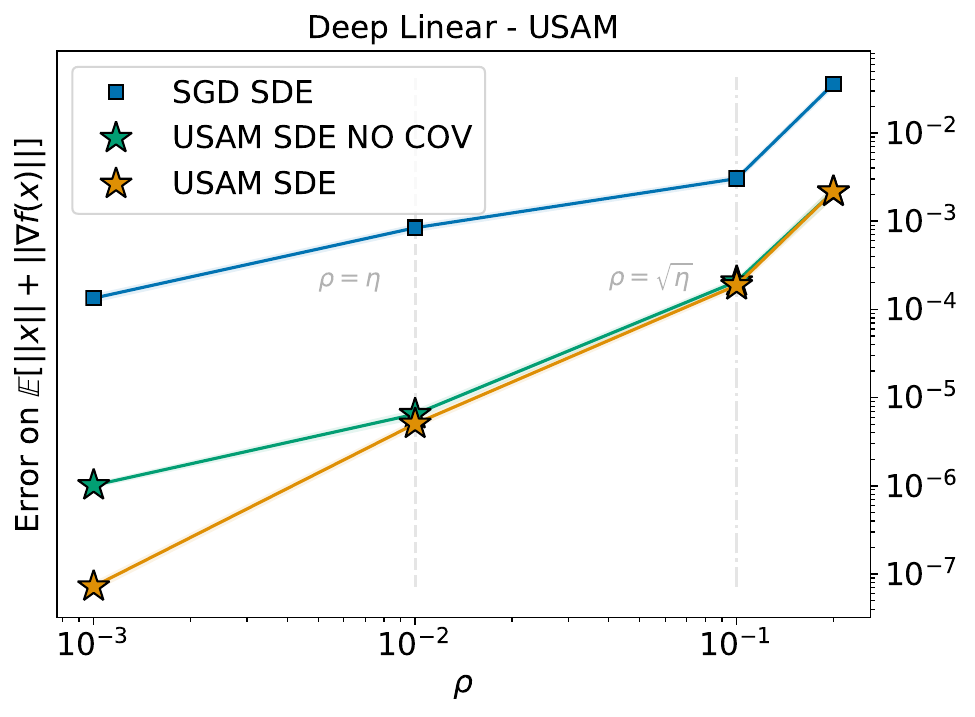} }}%
    \subfloat{{\includegraphics[width=0.24\linewidth]{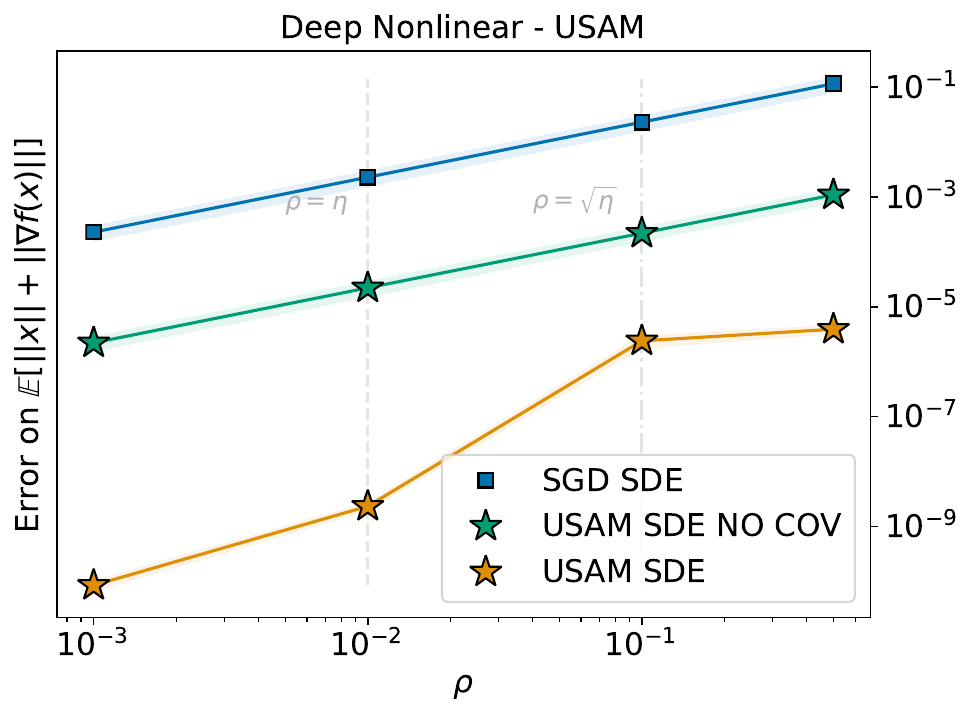} }}%
    \caption{Ablation of the USAM SDE terms as the perturbation radius $\rho$ varies. Each panel reports the maximum trajectory-level error in $g_1(x)=\|x\|+\|\nabla f(x)\|$ on a different problem: quadratic loss, teacher--student, deep linear classification, and deep nonlinear classification. The comparison shows that the full USAM SDE, including the curvature-dependent covariance term, gives smaller errors than either the SGD SDE or the drift-only/no-covariance approximation.}%
    \label{sam:fig:Verif_Rho_NO_COV_USAM}%
\end{figure}

\begin{figure}%
    \centering
    \subfloat{{\includegraphics[width=0.24\linewidth]{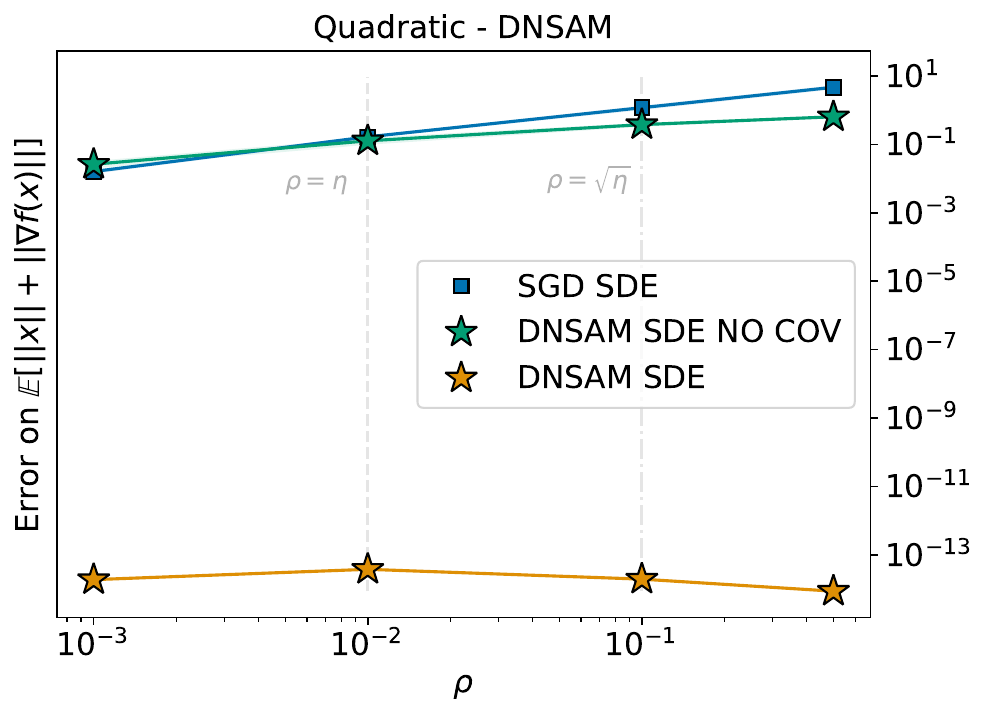} }}%
    \subfloat{{\includegraphics[width=0.24\linewidth]{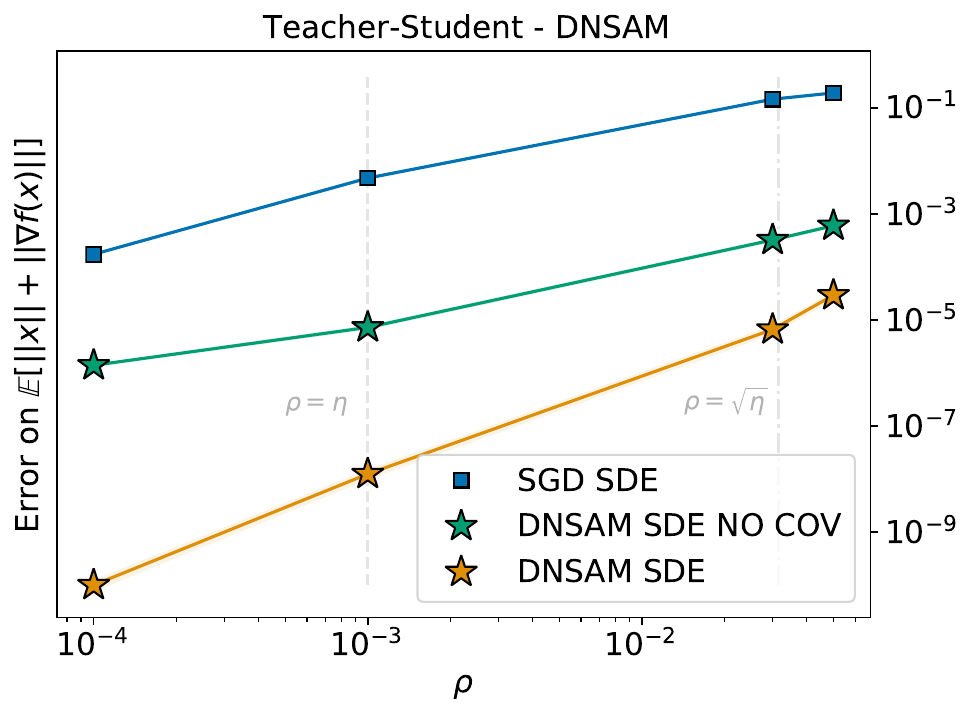} }}
    \subfloat{{\includegraphics[width=0.24\linewidth]{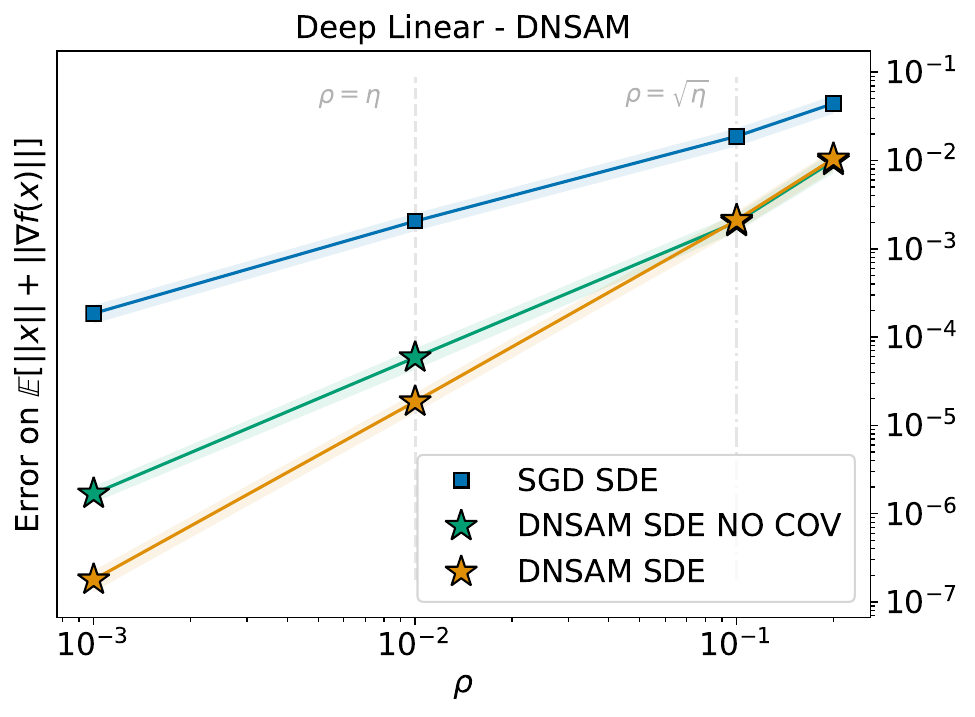} }}%
    \subfloat{{\includegraphics[width=0.24\linewidth]{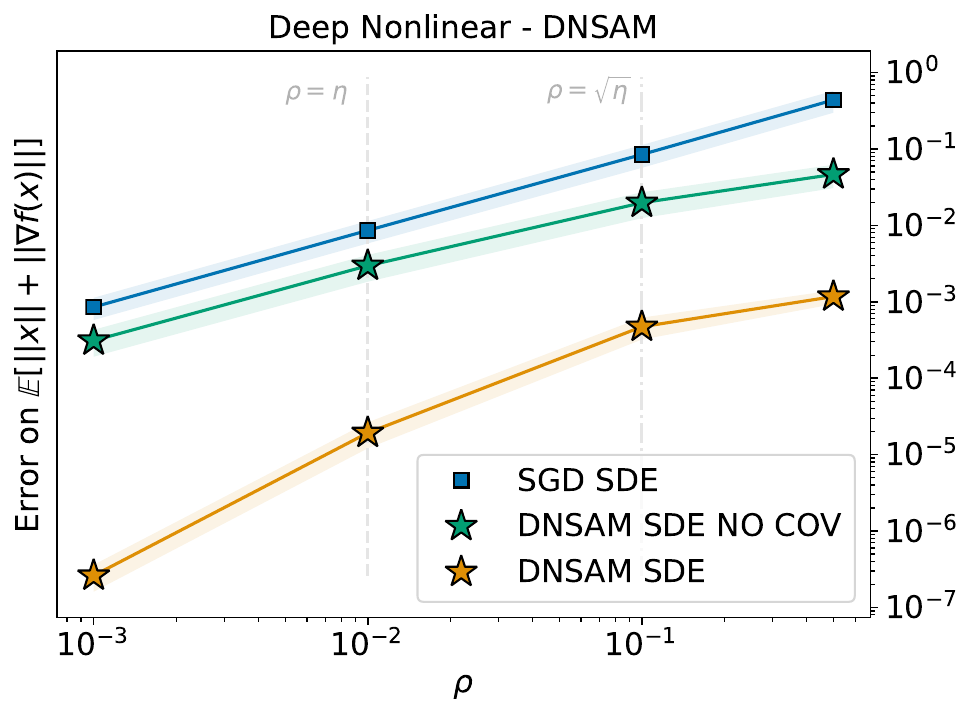} }}%
    \caption{Ablation of the DNSAM SDE terms as the perturbation radius $\rho$ varies. Each panel reports the maximum trajectory-level error in $g_1(x)=\|x\|+\|\nabla f(x)\|$ on a different problem: quadratic loss, teacher--student, deep linear classification, and deep nonlinear classification. The full DNSAM SDE gives the smallest errors, confirming that the curvature-dependent diffusion term is needed to model DNSAM accurately.}
    \label{sam:fig:Verif_Rho_NO_COV_SAM}%
\end{figure}

In Figure~\ref{sam:fig:Verif_Rho_NO_COV_USAM} we observe how approximating USAM with the SGD SDE (Eq.~\ref{sam:eq:SGD_Equation_Insights}) brings a large error in all four cases. Introducing the correct drift but excluding the correct covariance, i.e., using Eq.~\ref{sam:eq:USAM_SDE_NO_COV}, reduces the error, but the best performer is the complete USAM SDE Eq.~\ref{sam:eq:USAM_SDE_Insights}. From Figure~\ref{sam:fig:Verif_Rho_NO_COV_SAM}, the same observations hold for DNSAM.

From these experiments, we understand that naively adding noise to the ODEs of USAM and SAM does not provide SDEs with sufficient approximation power. This is consistent with our proofs.

\subsection{Quadratic Landscape}\label{sam:appendix:quadratic}

\paragraph{Interplay Between Hessian, $\rho$, and the Noise.}

\begin{figure}%
    \centering
    \subfloat{{\includegraphics[width=0.32\linewidth]{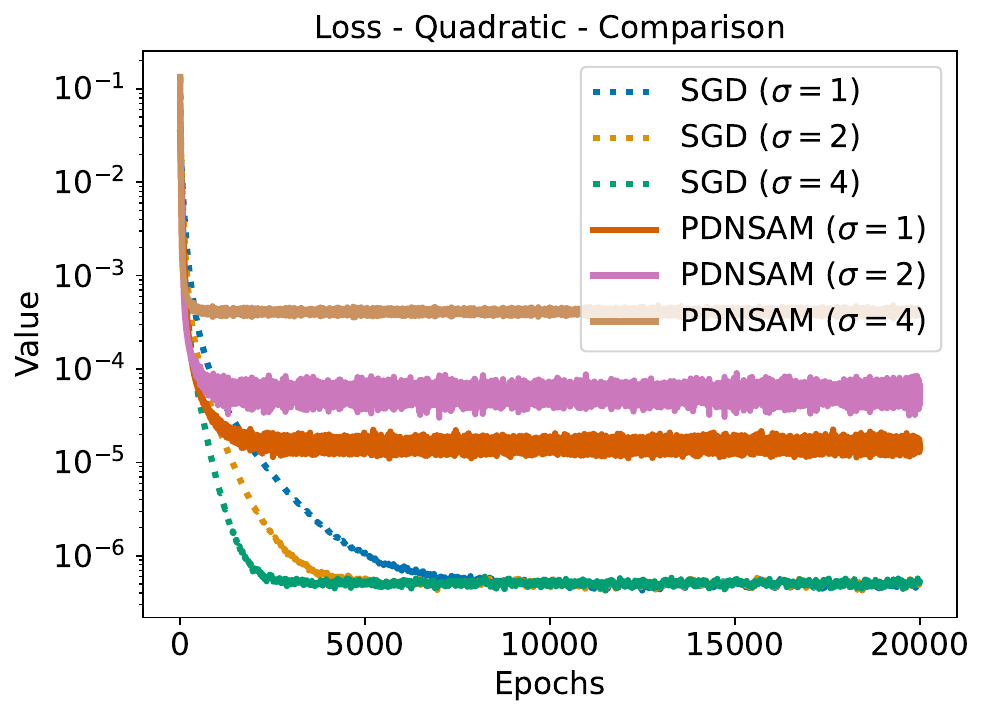} }}%
    \subfloat{{\includegraphics[width=0.32\linewidth]{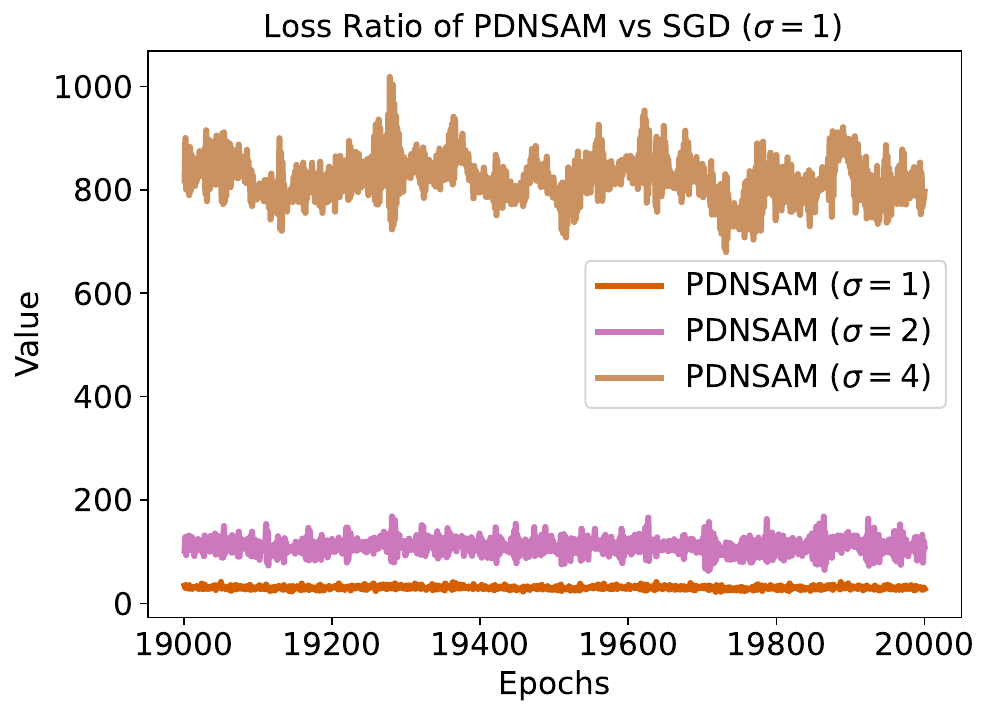} }}%
    \caption{Role of the Hessian - Left: Comparison between SGD and PDNSAM for fixed rho and larger Hessians. Right: Ratio between the Loss of DNSAM for different scaling of the Hessian by the loss of the unscaled case of SGD.}%

    \label{sam:fig:SAM_SGD_Hessian_Noise}%
\end{figure}

In this paragraph, we provide additional details regarding the interplay between the Hessian, $\rho$, and the noise. In the first experiment represented in Figure~\ref{sam:fig:SAM_SGD_Hessian_Noise}, we fix $\rho = \sqrt{\eta}$, where $\eta=0.001$ is the learning rate. Then, we fix the Hessian $H \in \mathbb{R}^{100 \times 100}$ to be diagonal with random positive eigenvalues. Then, we select the scaling factors $\sigma \in \{1, 2, 4 \}$. For each value of $\sigma$, we optimize the quadratic loss with SGD and DNSAM where the Hessian is scaled up by a factor $\sigma$. The starting point is $x_0 = (0.02, \cdots, 0.02)$ and the number of iterations is $20000$. The results are averaged over $5$ runs.

In the second experiment represented in Figure~\ref{sam:fig:SAM_SGD_Rho_Noise}, we fix the Hessian $H$ with random positive eigenvalues. Then, we select $\rho = \sqrt{\eta}$, where $\eta=0.001$ is the learning rate. Then, we select the scaling factors $\sigma \in \{1, 2, 4 \}$. For each value of $\sigma$, we optimize the quadratic loss with SGD and DNSAM where the Hessian is fixed, and $\rho$ is scaled up by a factor $\sigma$. The starting point is $x_0 = (0.02, \cdots, 0.02)$ and the number of iterations is $20000$. The results are averaged over $5$ runs.

\begin{figure}%
    \centering
    \subfloat{{\includegraphics[width=0.32\linewidth]{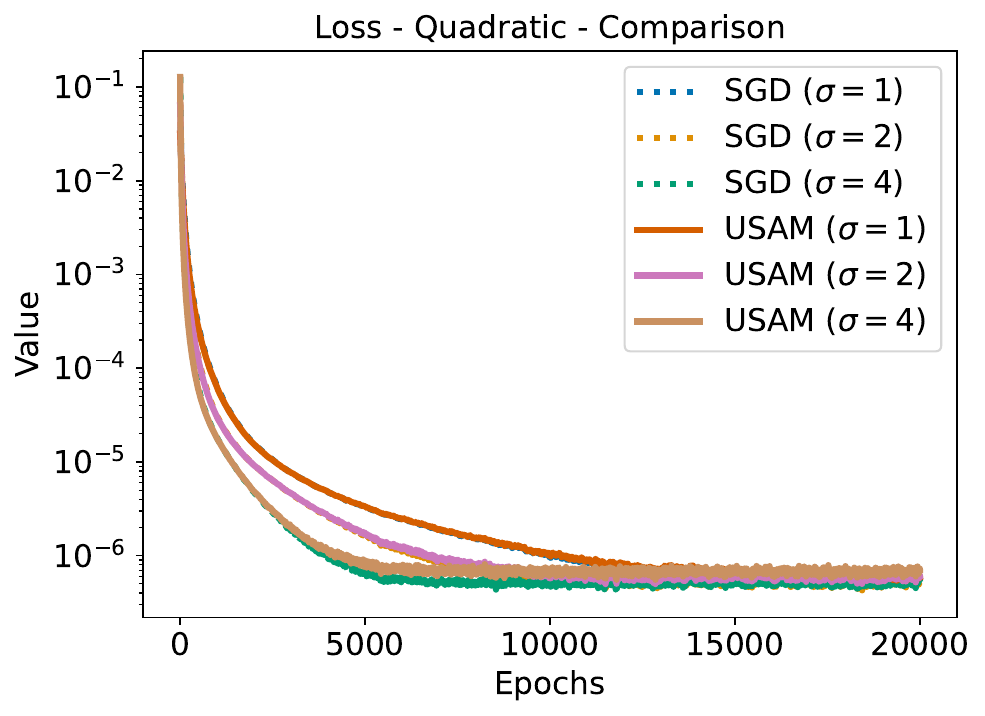} }}%
    \subfloat{{\includegraphics[width=0.32\linewidth]{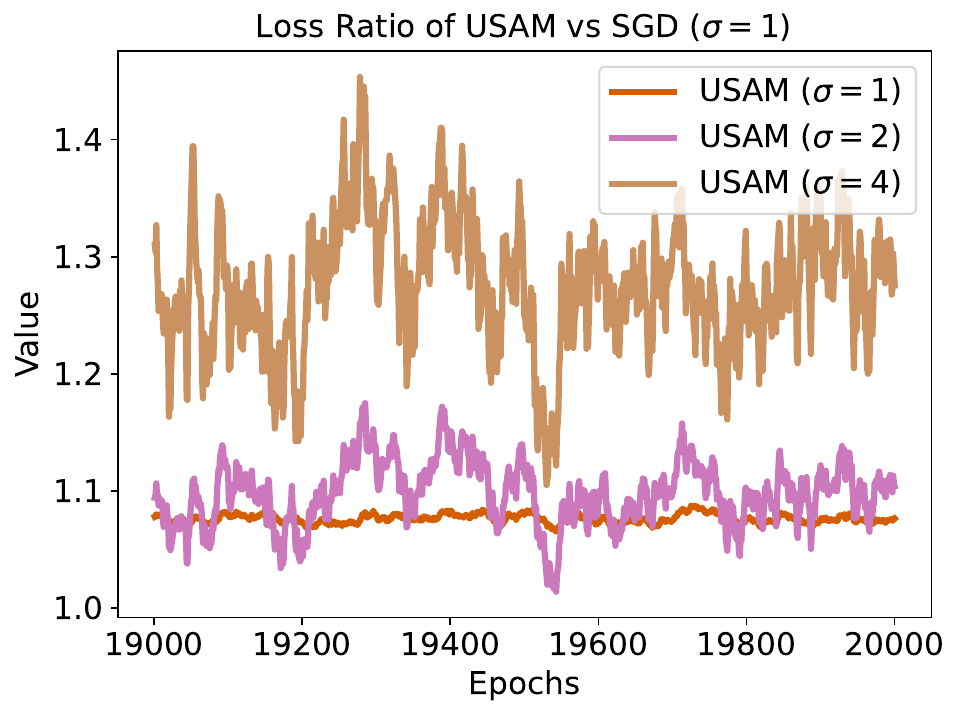} }}%
    \caption{Role of the Hessian - Left: Comparison between SGD and USAM for fixed rho and larger Hessians. Right: Ratio between the Loss of USAM for different scaling of the Hessian by the loss of the unscaled case of SGD.}%

    \label{sam:fig:USAM_SGD_Hessian_Noise}%
\end{figure}

The very same setup holds for the experiments carried out for USAM and is represented in Figure~\ref{sam:fig:USAM_SGD_Hessian_Noise} and Figure~\ref{sam:fig:USAM_SGD_Rho_Noise}.

\begin{figure}%
    \centering
    \subfloat{{\includegraphics[width=0.32\linewidth]{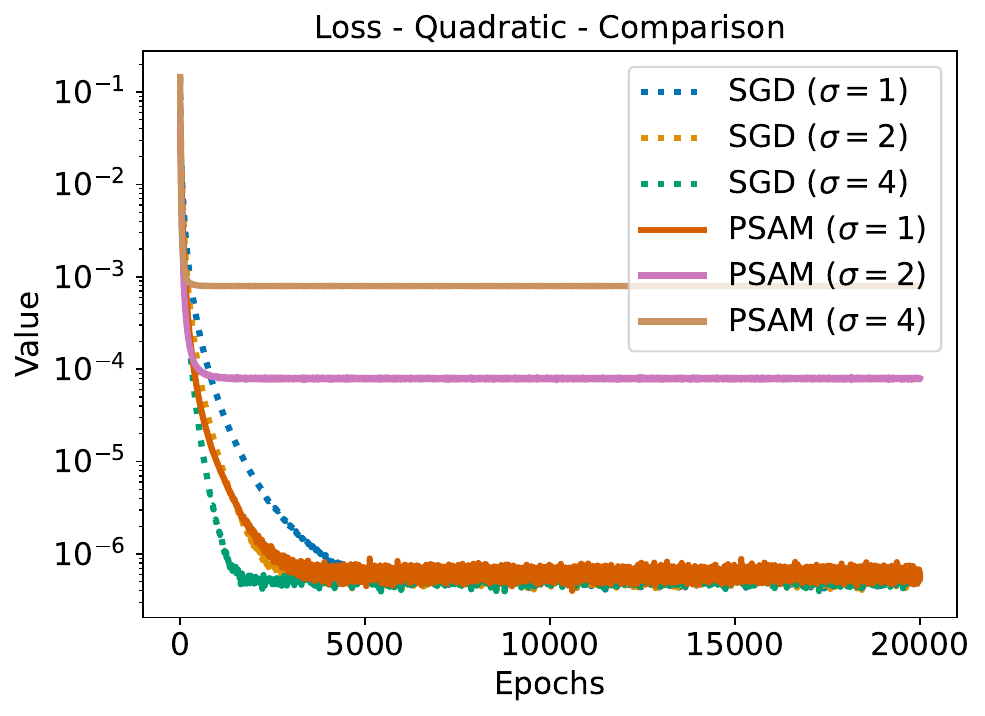} }}%
    \subfloat{{\includegraphics[width=0.32\linewidth]{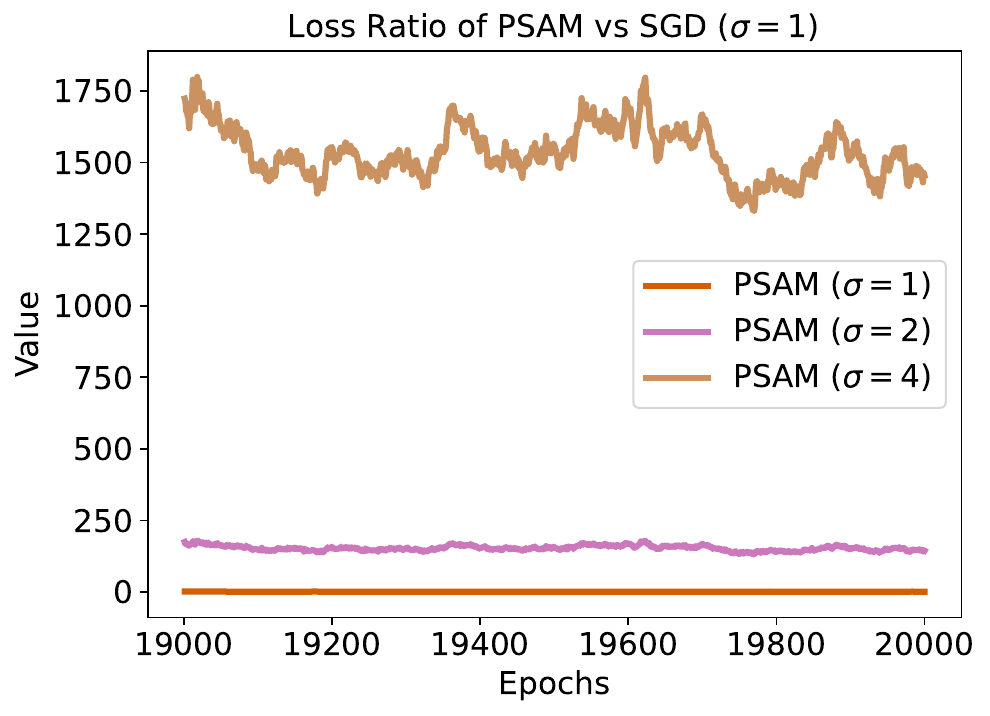} }}%
    \caption{Role of the Hessian - Left: Comparison between SGD and PSAM for fixed rho and larger Hessians. Right: Ratio between the Loss of PSAM for different scaling of the Hessian by the loss of the unscaled case of SGD.}%

    \label{sam:fig:True_SAM_SGD_Hessian_Noise}%
\end{figure}

\begin{figure}%
    \centering
    \subfloat{{\includegraphics[width=0.32\linewidth]{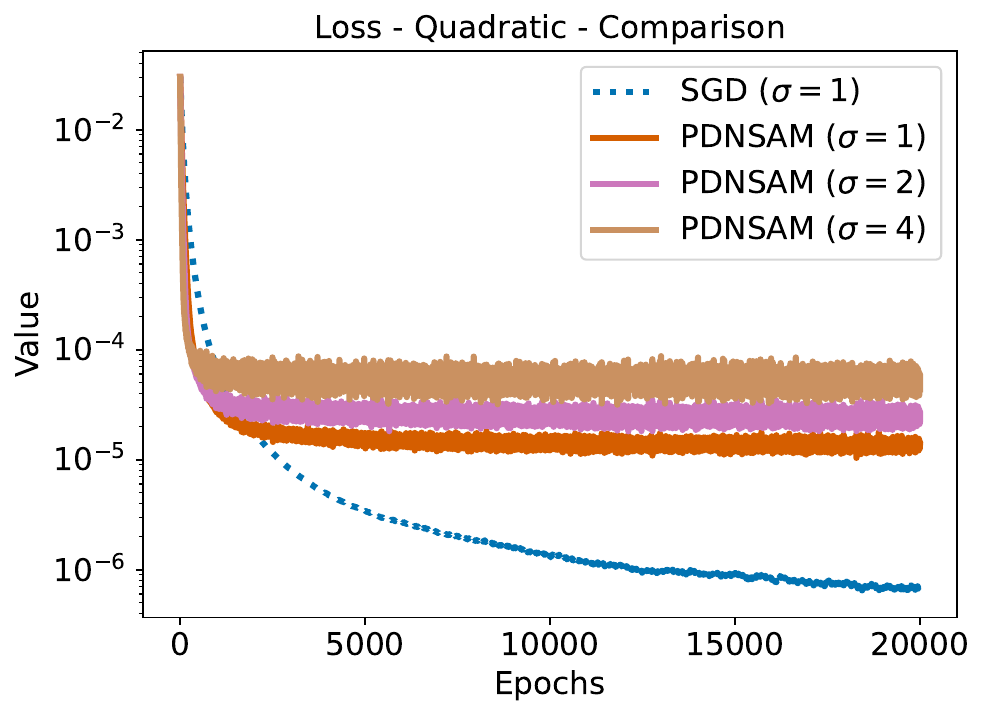} }}%
    \subfloat{{\includegraphics[width=0.32\linewidth]{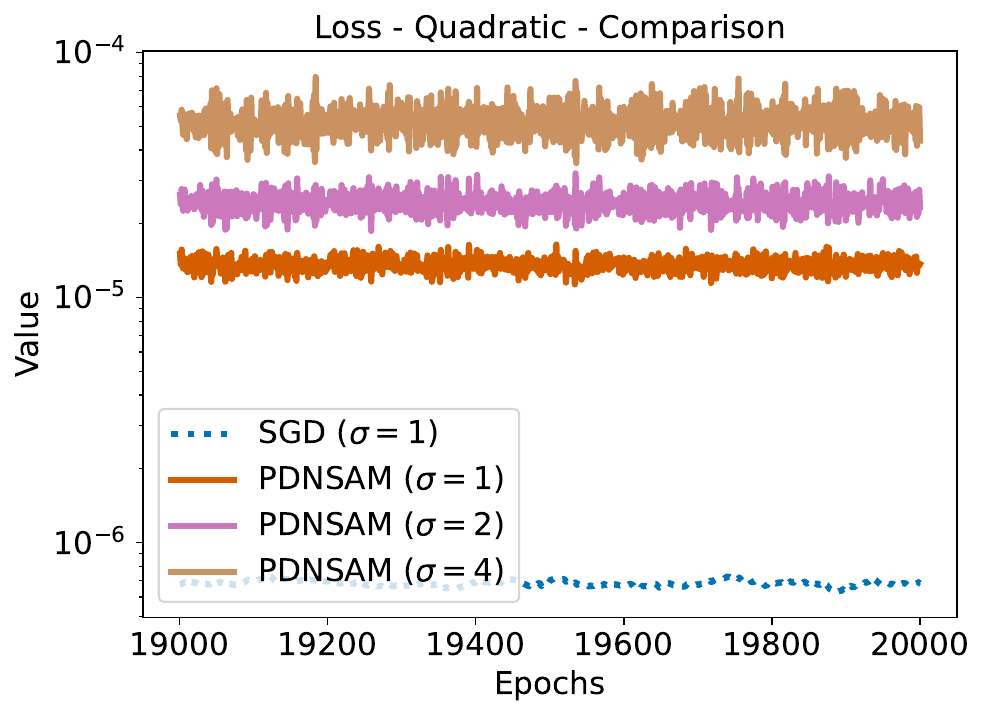} }}%
    \subfloat{{\includegraphics[width=0.32\linewidth]{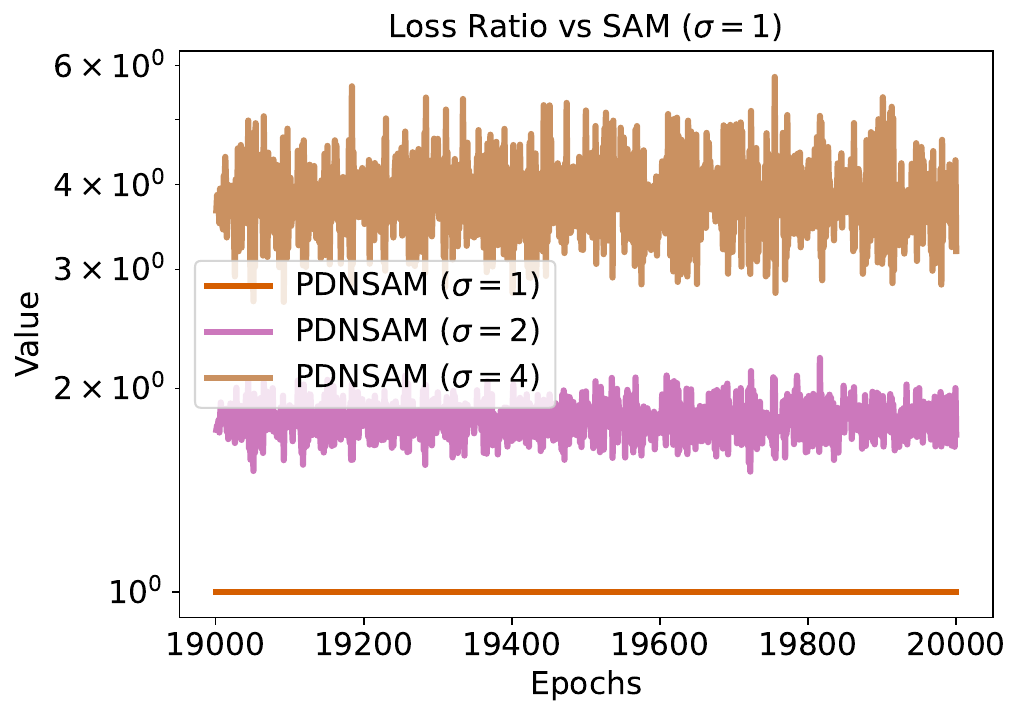} }}%
    \caption{Role of $\rho$ - Left: Comparison between SGD and DNSAM for fixed Hessian and larger $\rho$ values. Center: Zoom at convergence. Right: Ratio between the Loss of DNSAM for different scaling of the Hessian by the loss of the unscaled case of DNSAM.}%

    \label{sam:fig:SAM_SGD_Rho_Noise}%
\end{figure}

\begin{figure}%
    \centering
    \subfloat{{\includegraphics[width=0.30\linewidth]{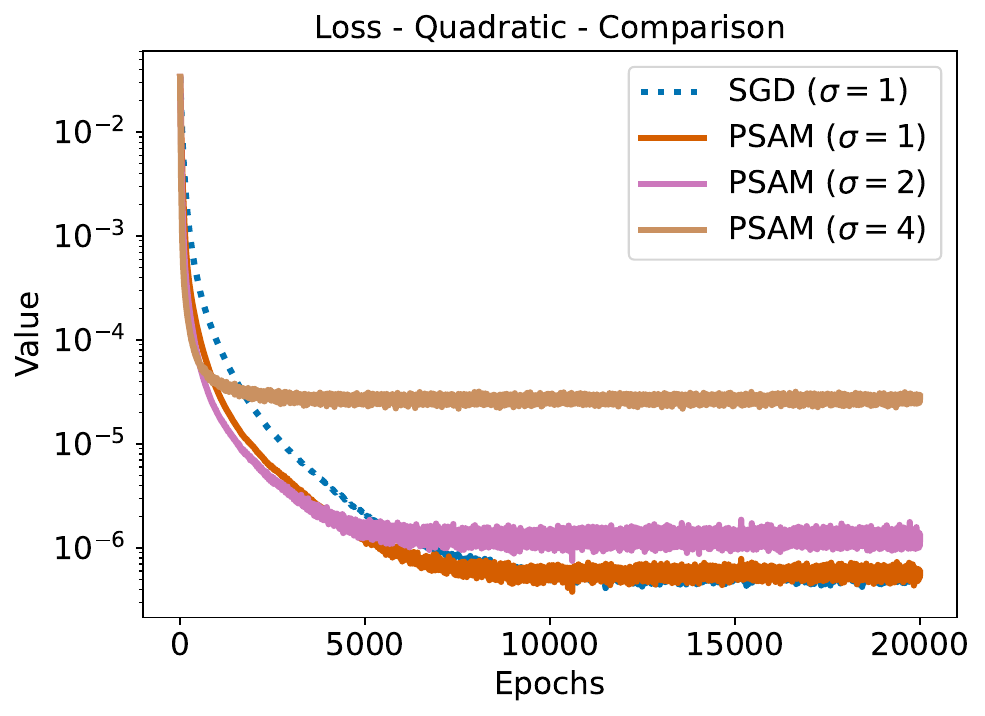} }}%
    \subfloat{{\includegraphics[width=0.34\linewidth]{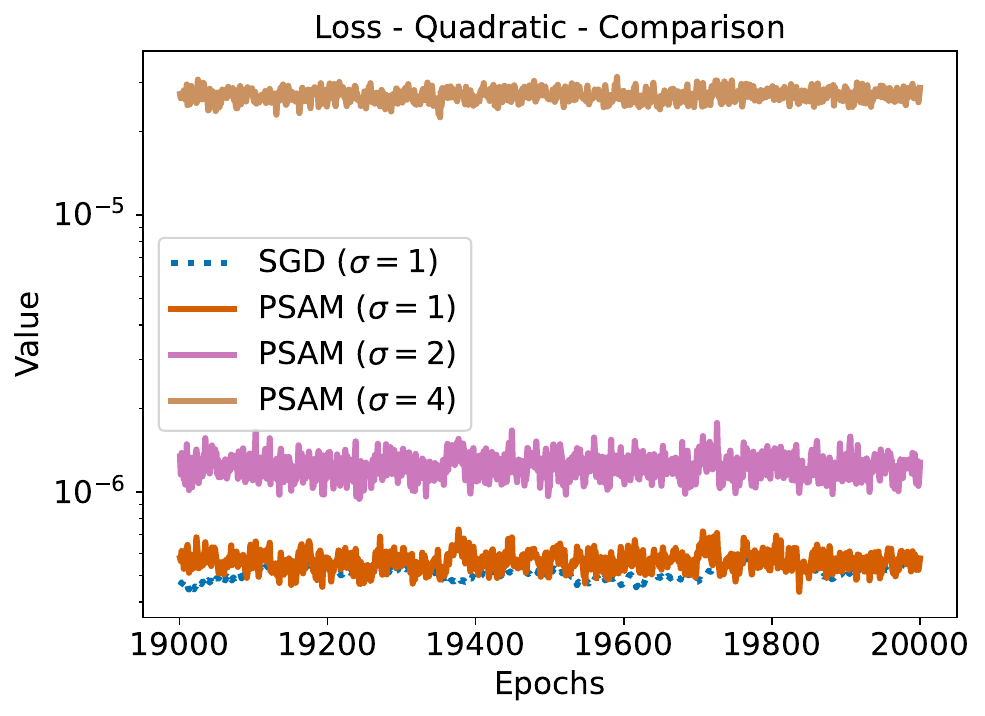} }}%
    \subfloat{{\includegraphics[width=0.33\linewidth]{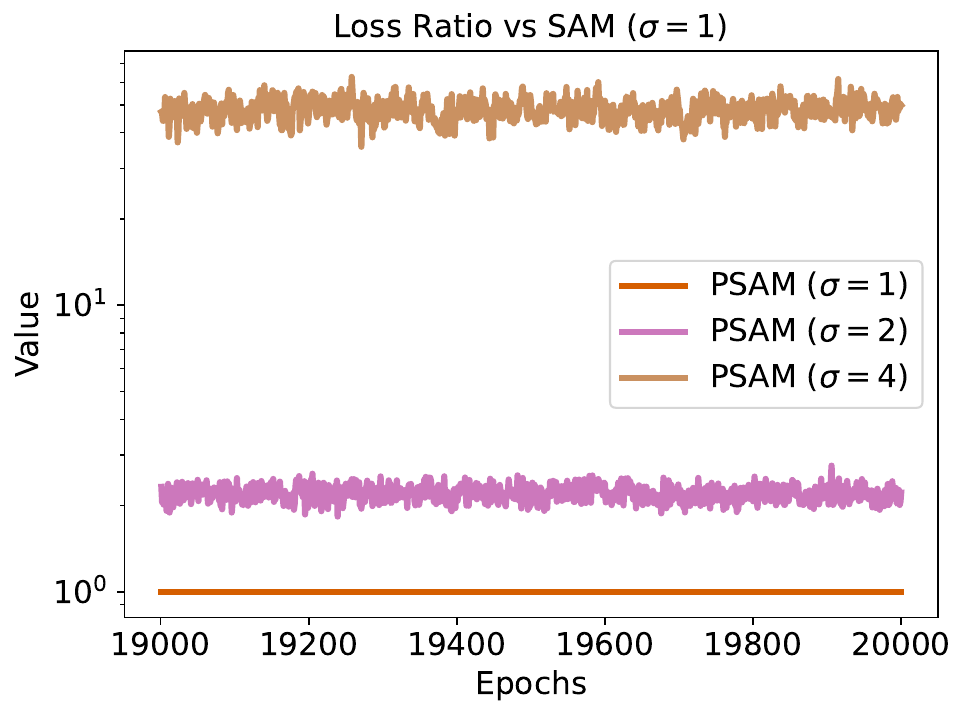} }}%
    \caption{Role of $\rho$ - Left: Comparison between SGD and PSAM for fixed Hessian and larger $\rho$ values. Center: Zoom at convergence. Right: Ratio between the Loss of PSAM for different scaling of the Hessian by the loss of the unscaled case of PSAM.}%

    \label{sam:fig:True_SAM_SGD_Rho_Noise}%
\end{figure}

\begin{figure}%
    \centering
    \subfloat{{\includegraphics[width=0.30\linewidth]{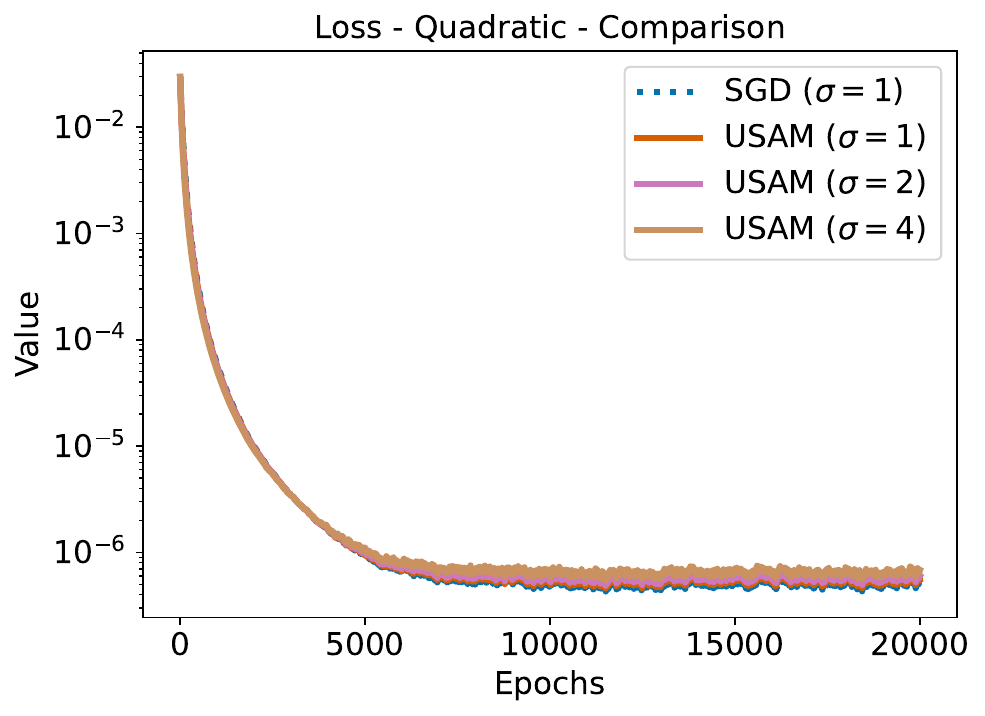} }}%
    \subfloat{{\includegraphics[width=0.34\linewidth]{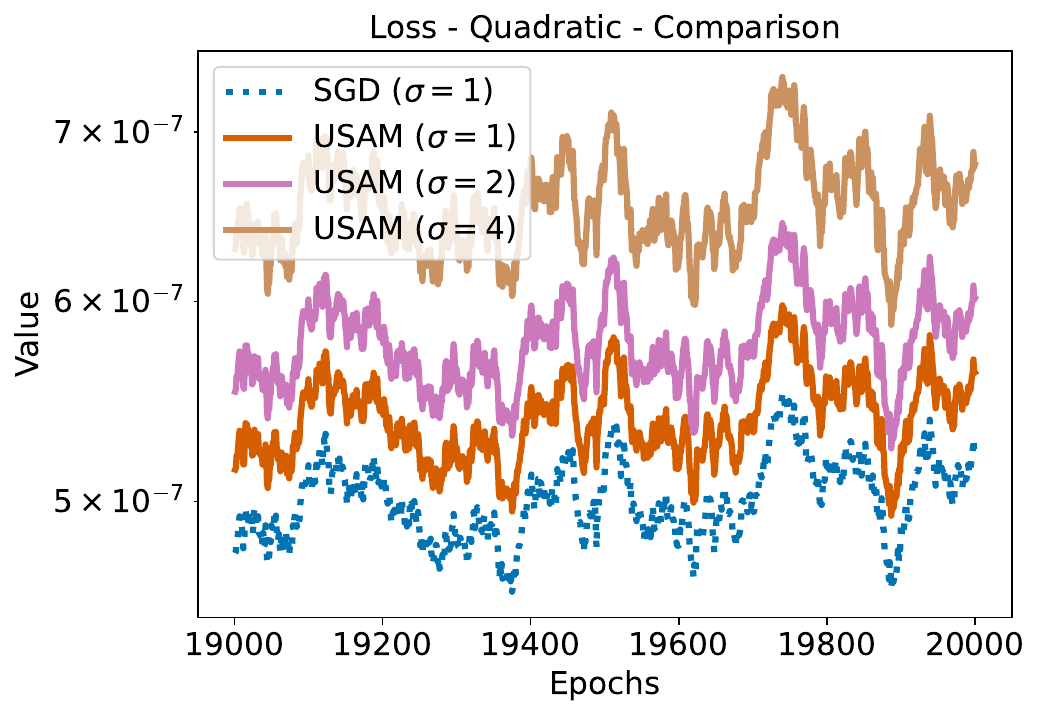} }}%
    \subfloat{{\includegraphics[width=0.33\linewidth]{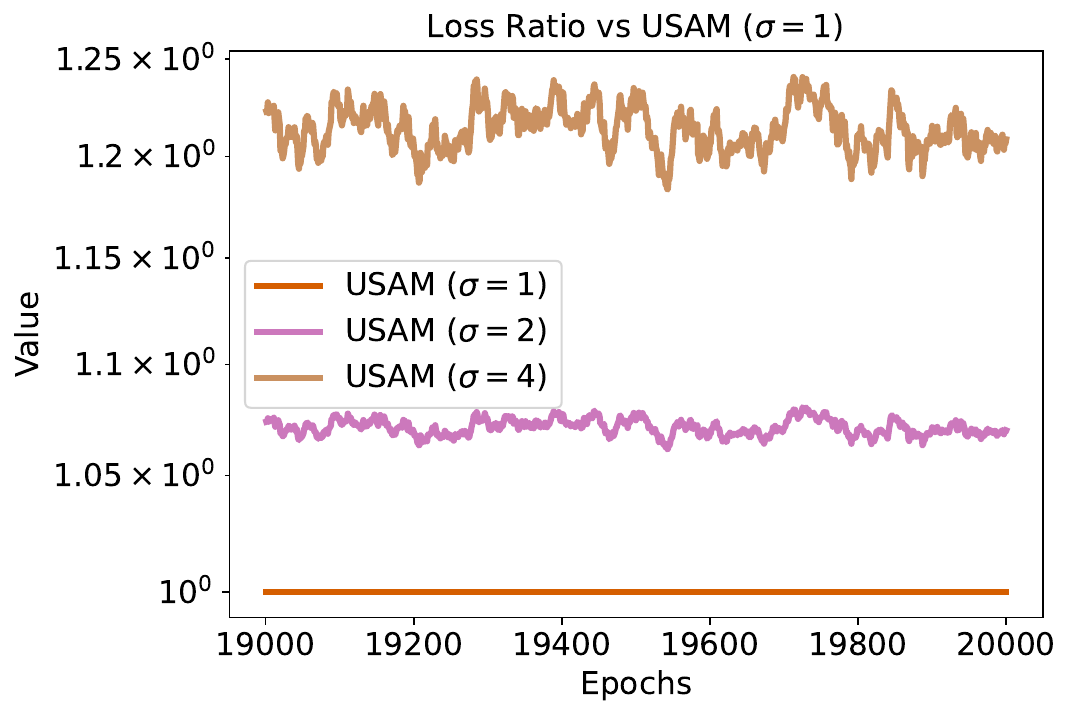} }}%
    \caption{Role of $\rho$ - Left: Comparison between SGD and USAM for fixed Hessian and larger $\rho$ values. Center: Zoom at convergence. Right: Ratio between the Loss of USAM for different scaling of the Hessian by the loss of the unscaled case of USAM.}%

    \label{sam:fig:USAM_SGD_Rho_Noise}%
\end{figure}

The very same setup holds for the experiments carried out for SAM and is represented in Figure~\ref{sam:fig:True_SAM_SGD_Hessian_Noise} and Figure~\ref{sam:fig:True_SAM_SGD_Rho_Noise}.

\begin{figure}%
    \centering
    \subfloat{{\includegraphics[width=0.24\linewidth]{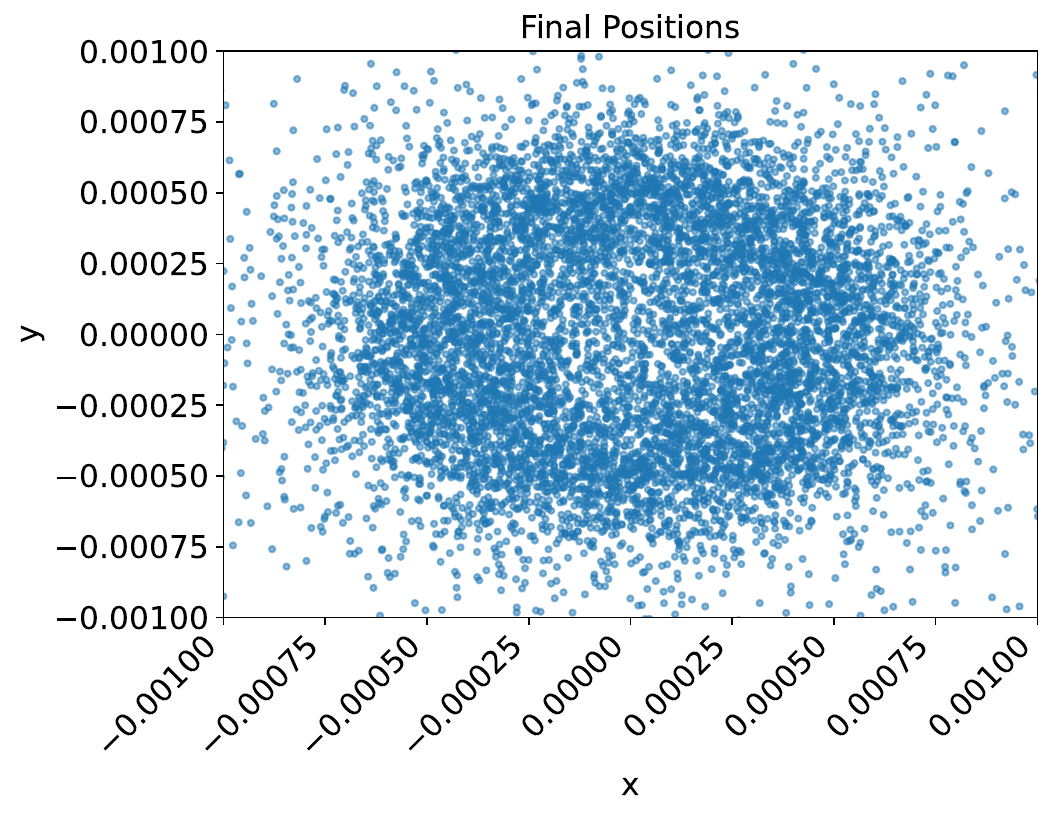} }}%
    \subfloat{{\includegraphics[width=0.24\linewidth]{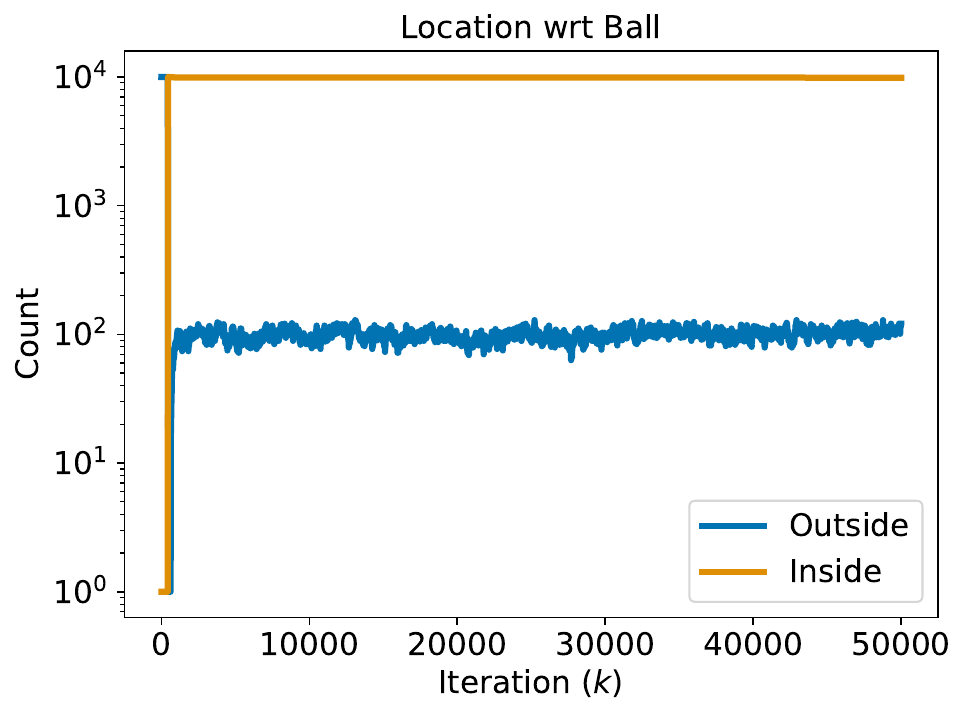} }}%
    \subfloat{{\includegraphics[width=0.24\linewidth]{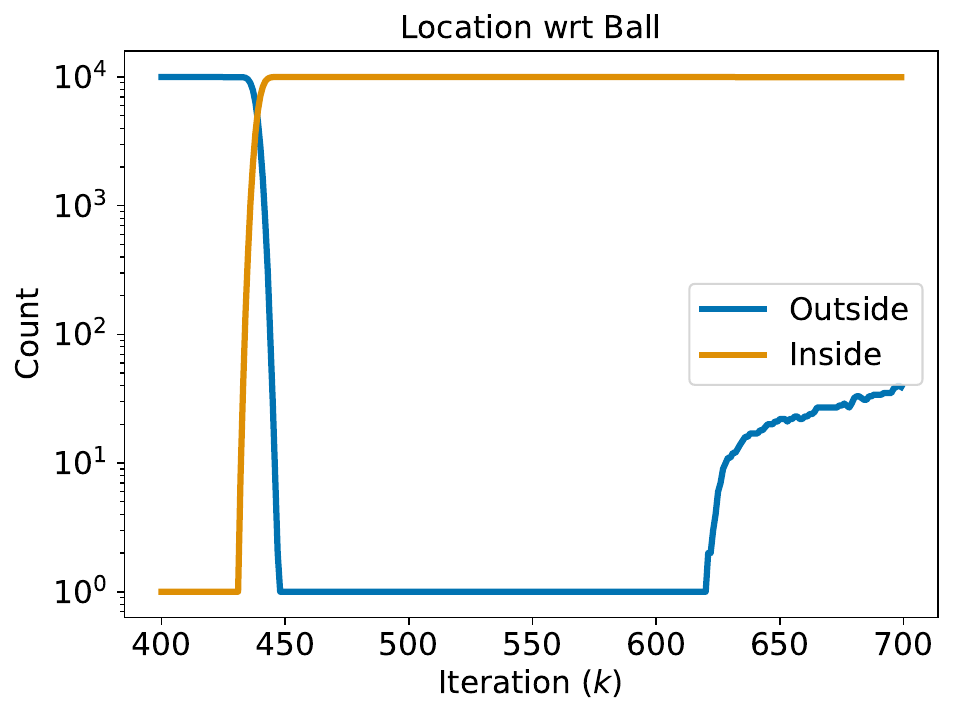} }}%
    \subfloat{{\includegraphics[width=0.24\linewidth]{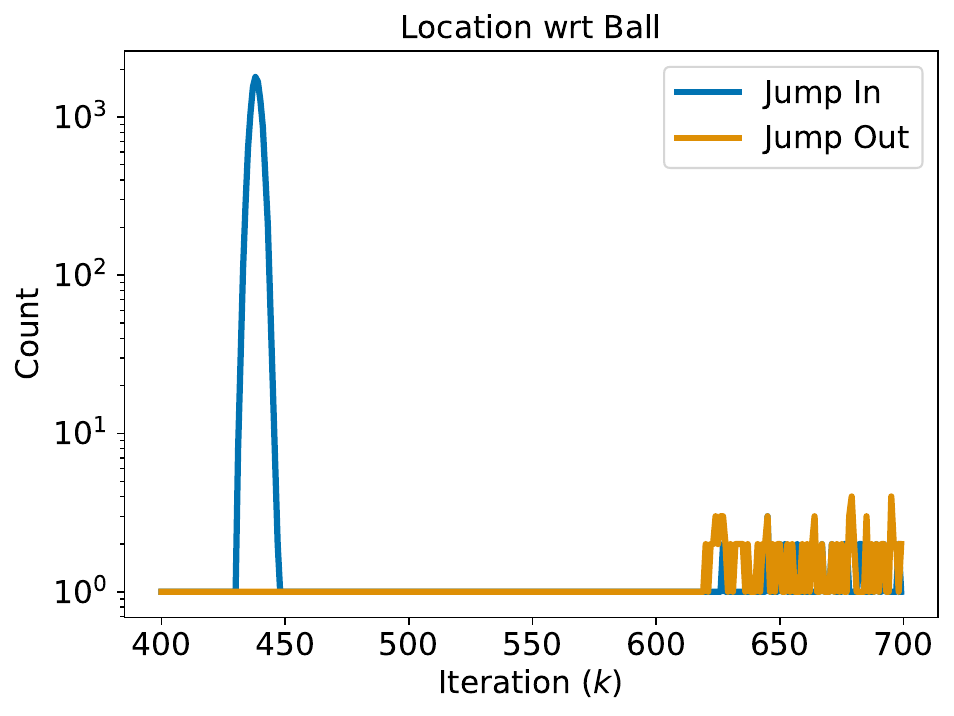} }}%
        \caption{Convex Quadratic - Left: The distribution of points is less dense near the origin; Center-Left: Number of trajectories outside a small ball around the origin increases over time; Center-Right: All the trajectories eventually enter the ball and then start exiting it; Right: There is a constant oscillation of points in and out of the ball.}%
    \label{sam:fig:SAM_Convex_StatDistr}%
\end{figure}

\paragraph{Stationary Distribution Convex Case.} In this paragraph, we provide the details of the experiment about the dynamics of the SDE of DNSAM in the quadratic convex case of dimension $2$. The Hessian is diagonal with both eigenvalues equal to $1$. We select $\rho = \sqrt{\eta}$, where $\eta=0.001$ is the learning rate. In the first image on the left of Figure~\ref{sam:fig:SAM_Convex_StatDistr}, we show the distribution of $10^{5}$ trajectories all starting at $(0.02, 0.02)$ after $5 \cdot 10^{4}$ iterations. In the second image, we plot the number of trajectories that at a certain time are inside a ball of radius $0.007$, e.g., close to the origin. As we can see in greater detail in the third image, all of them are initialized outside such a ball, then they get attracted inside, and around the $600$-th iteration they get repelled out of it. We highlight that the proportion of points inside/outside the ball is relatively stable. In the fourth image, we count the number of trajectories that are jumping in or out of such a ball. All of the trajectories enter the ball between the $400$-th and $500$-th iteration, and then they start jumping in and out after the iteration $600$. We conclude that this experimental evidence are supporting the claim that the origin attracts the dynamics, but repulses it at the moment that the trajectories get too close to it.

\paragraph{Stationary Distribution Saddle Case.} In this paragraph, we provide the details of the experiment about the dynamics of the SDE of DNSAM in the quadratic saddle case of dimension $2$. The Hessian is diagonal with eigenvalues equal to $1$ and $-1$. We select $\rho = \sqrt{\eta}$, where $\eta=0.001$ is the learning rate. In the first image on the left of Figure~\ref{sam:fig:SAM_Saddle_StatDistr}, we show the distribution of $10^{5}$ trajectories all starting at $(0.02, 0.02)$ after $5 \cdot 10^{4}$ iterations. In the second image, we plot the number of trajectories that at a certain time are inside a ball of radius $0.007$, e.g., close to the origin. As we can see in greater detail in the third image, all of them are initialized outside such a ball, then they get attracted inside, and around the $1200$-th iteration they get repelled out of it. We highlight that the proportion of points outside the ball is stably increasing, meaning that the trajectories are slowly escaping from the saddle. In the fourth image, we count the number of trajectories that are jumping in or out of such a ball. All of the trajectories enter the ball between the $950$-th and $1000$-th iteration, and then they start jumping in and out after the iteration $1200$. We conclude that this experimental evidence are supporting the claim that the origin attracts the dynamics, but repulses it at the moment that the trajectories get too close to it, even when this is a saddle.

\begin{figure}%
    \centering
    \subfloat{{\includegraphics[width=0.24\linewidth]{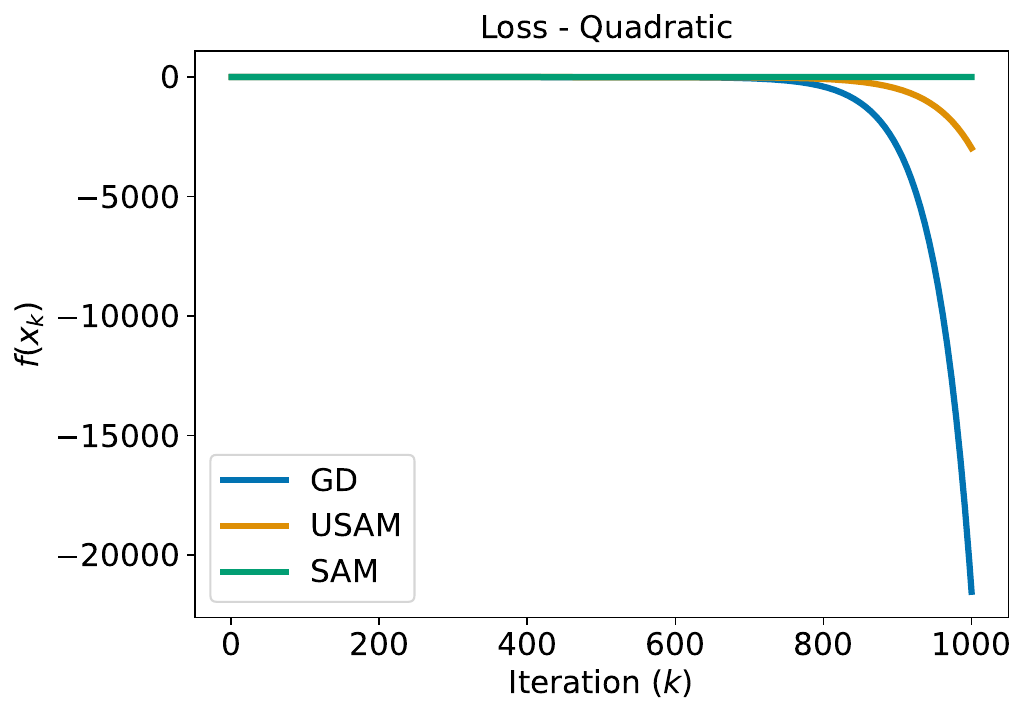} }}%
    \subfloat{{\includegraphics[width=0.24\linewidth]{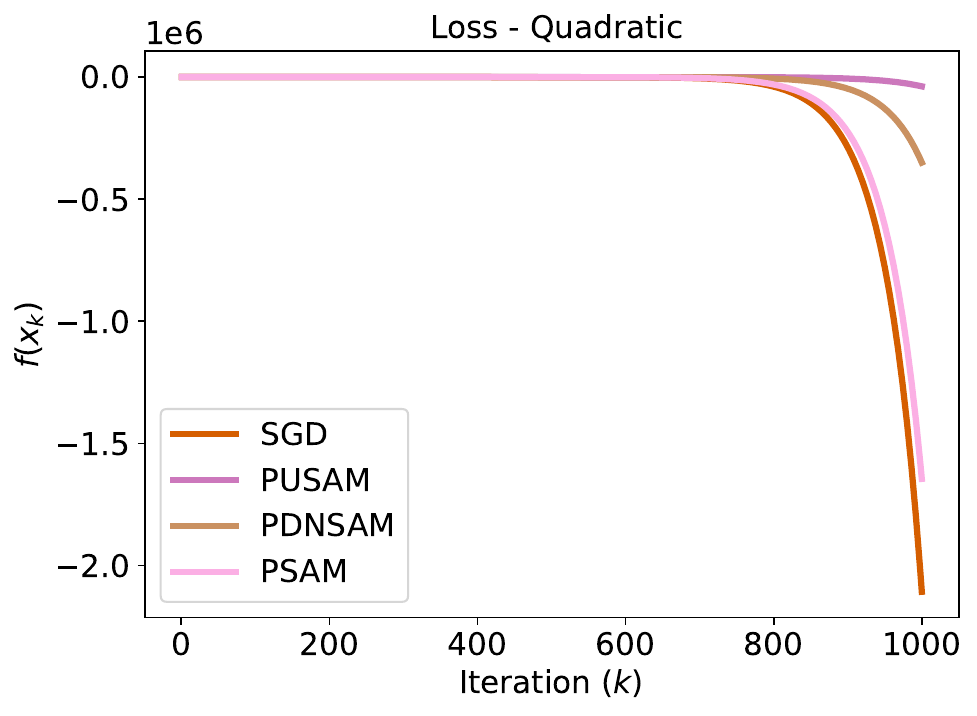} }}%
    \subfloat{{\includegraphics[width=0.24\linewidth]{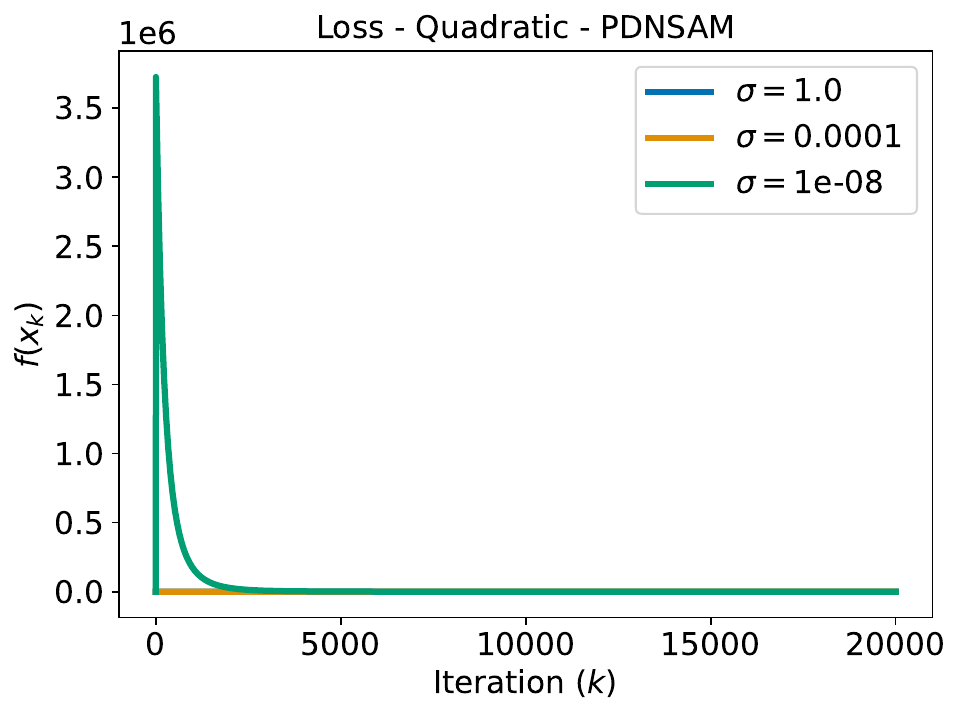} }}%
    \subfloat{{\includegraphics[width=0.24\linewidth]{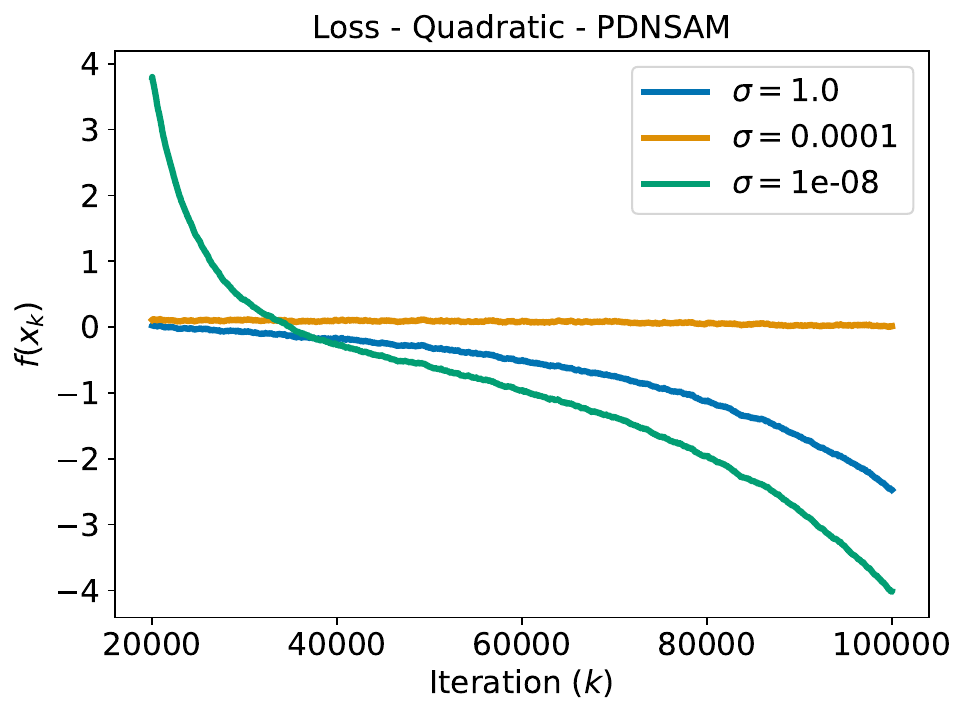} }} \\
    \subfloat{{\includegraphics[width=0.24\linewidth]{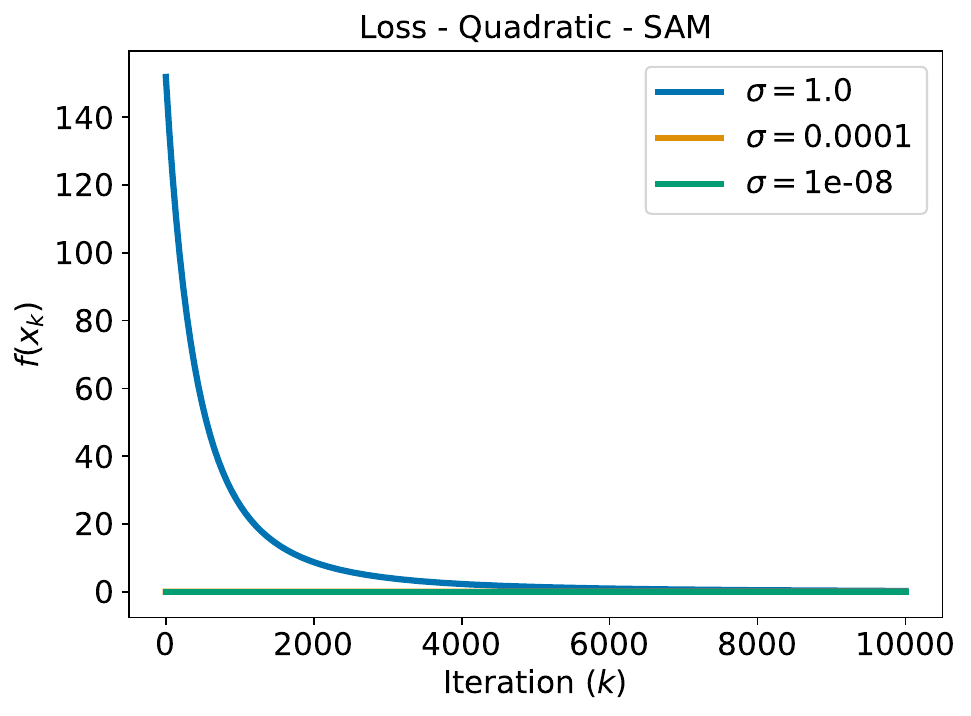} }}%
    \subfloat{{\includegraphics[width=0.24\linewidth]{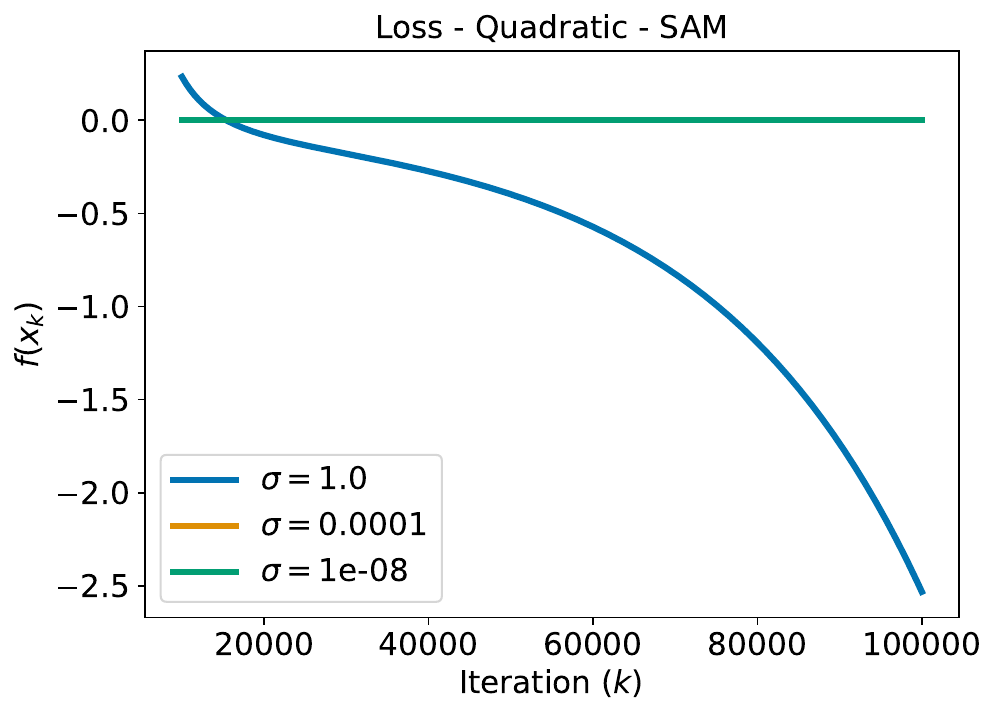} }}
    \subfloat{{\includegraphics[width=0.24\linewidth]{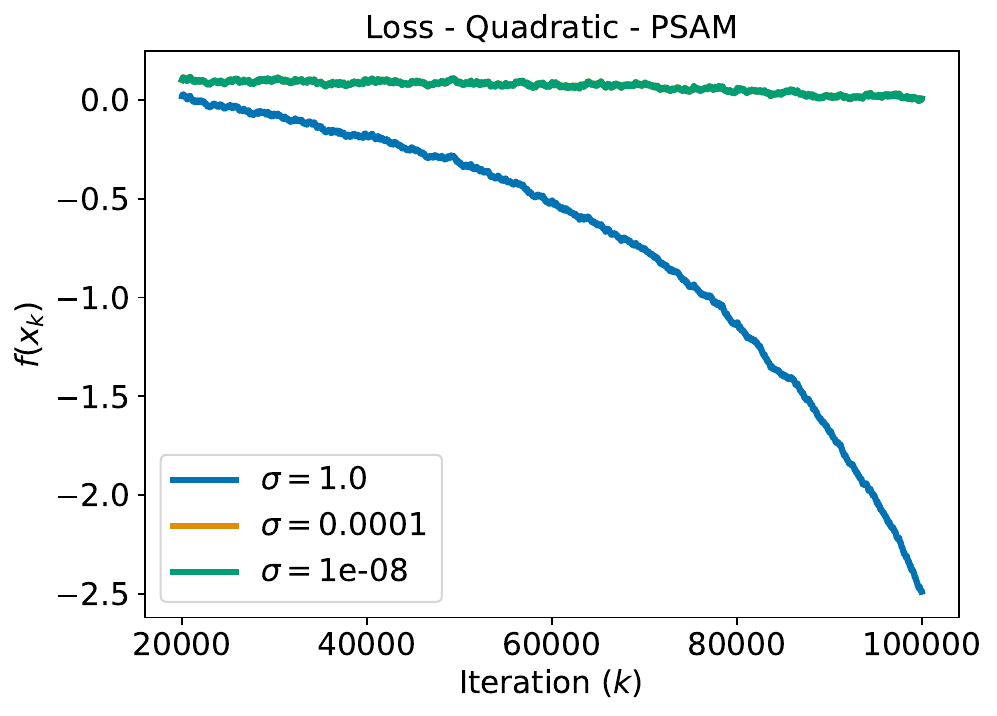} }}%
    \subfloat{{\includegraphics[width=0.24\linewidth]{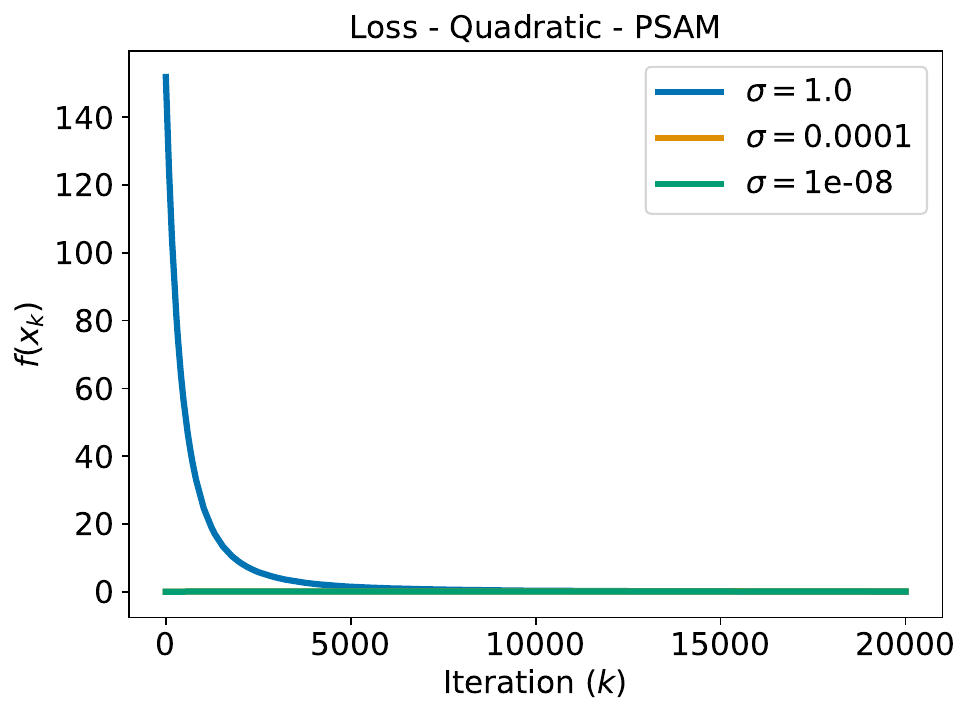} }}
    \caption{Escaping the Saddle - Top-Left: Comparison between GD, SAM, and USAM at escaping from a quadratic saddle. Top-Center-Left: Comparison between PGD, PSAM, PDNSAM, and PUSAM at escaping from a quadratic saddle. Top-Center-Right: If close enough to the origin, PDNSAM escapes from the origin immediately due to a volatility spike. Top-Right: The PDNSAM initialized far from the origin starts escaping from it, and the PSAM, which jumped away from it efficiently, escapes the saddle. \\
    Bottom: Both SAM and PSAM get stuck in the origin if initialized too close to it.}%
    \label{sam:fig:SAM_Saddle_Escape}%
\end{figure}

\paragraph{Escaping the Saddle - Low Dimensional.} In this paragraph, we provide details for the Escaping the Saddle experiment in dimension $d=2$. As in the previous experiment, the saddle is a quadratic of dimension $2$ and its Hessian is diagonal with eigenvalues equal to $1$ and $-1$. We select $\rho = \sqrt{\eta}$, where $\eta=0.001$ is the learning rate. We initialize the GD, USAM, SAM, SGD, PUSAM, DNSAM, and PSAM at the point $x_{0}=(0,0.01)$, e.g., in the direction of the fastest escape from the saddle. On the left panel of Figure~\ref{sam:fig:SAM_Saddle_Escape}, we observe that GD and USAM manage to escape the saddle while SAM remains stuck. We highlight that running for more iterations would not change this as SAM is oscillating across the origin. In the second figure, we observe that the stochastic optimizers escape the saddle quicker than their deterministic counterpart and even PSAM and DNSAM manage to escape. Results are averaged over $3$ runs.

\paragraph{Escaping the Saddle - High Dimensional.} In this paragraph, we provide details for the Escaping the Saddle experiment in dimension $d=400$. We fix the Hessian $H \in \mathbb{R}^{400 \times 400}$ to be diagonal with random positive eigenvalues. To simulate a saddle, we flip the sign of the smallest $10$ eigenvalues. We select $\rho = \sqrt{\eta}$, where $\eta=0.001$ is the learning rate. We study the optimization dynamics of SAM, PSAM, and PDNSAM as we initialize the process closer and closer to the saddle at the origin. The starting point $x_0=(1, \cdots, 1)$ is scaled with factors $\sigma \in \{ 10^{0}, 10^{-4}, 10^{-8} \}$ and we notice that the one scaled with $\sigma = 1$ escapes slowly from the saddle. The one scaled with $\sigma=10^{-8}$ experiences a sharp spike in volatility and jumps away from the origin and ends up escaping the saddle faster than the previous case. Finally, the one scaled with $\sigma=10^{-4}$ stays trapped in the saddle. Results are represented in Figure~\ref{sam:fig:SAM_Saddle_Escape}. Results are averaged over $3$ runs.

\subsection{Linear Autoencoder}\label{sam:appendix:autoencoder}
In this paragraph, we provide additional details regarding the Linear Autoencoder experiment. In this experiment, we approximate the Identity matrix of dimension 20 as the product of two square matrices $W1$ and $W2$. As described in \citet{kunin2019loss}, there is a saddle of the loss function around the origin. Inspired by the results obtained for the quadratic landscape, we test if SAM and its variants struggle to escape this saddle as well. To do this, we initialize the two matrices with entries normally distributed. We select $\rho = \sqrt{\eta}$, where $\eta=0.001$ is the learning rate. Then, we study the dynamics of the optimization process in case we scale the matrices by a factor $\sigma \in \{10^{-2}, 10^{-3}, 5 \cdot 10^{-3}, 10^{-4}, 10^{-5}\}$. As we can see from the first image of Figure~\ref{sam:fig:SAM_Autoencoder}, initializing SAM far from the origin, that is $\sigma = 0.01$, allows SAM to optimize the loss. Decreasing $\sigma$ implies that SAM becomes slower and slower at escaping the loss until it can no longer escape. The second image shows that the very same happens if we use DNSAM. However, if the process is initialized extremely close to the origin, that is $\sigma = 10^{-5}$, then the process enjoys a volatility spike that pushes it away from the origin. This allows the process to escape the saddle quickly and effectively. In the third image, we observe that similarly to SAM, PSAM becomes slower at escaping if $\sigma$ is lower. In the fourth image, we compare the behavior of GD, USAM, SAM, PGD, PUSAM, DNSAM, and PSAM where $\sigma = 10^{-5}$. We observe that DNSAM is the fastest algorithm to escape the saddle, followed by the others. As expected, SAM does not escape. Results are averaged over $3$ runs.

\subsection{Embedded Saddle}\label{sam:appendix:embedded}
\begin{figure}%
    \centering
    \subfloat{{\includegraphics[width=0.24\linewidth]{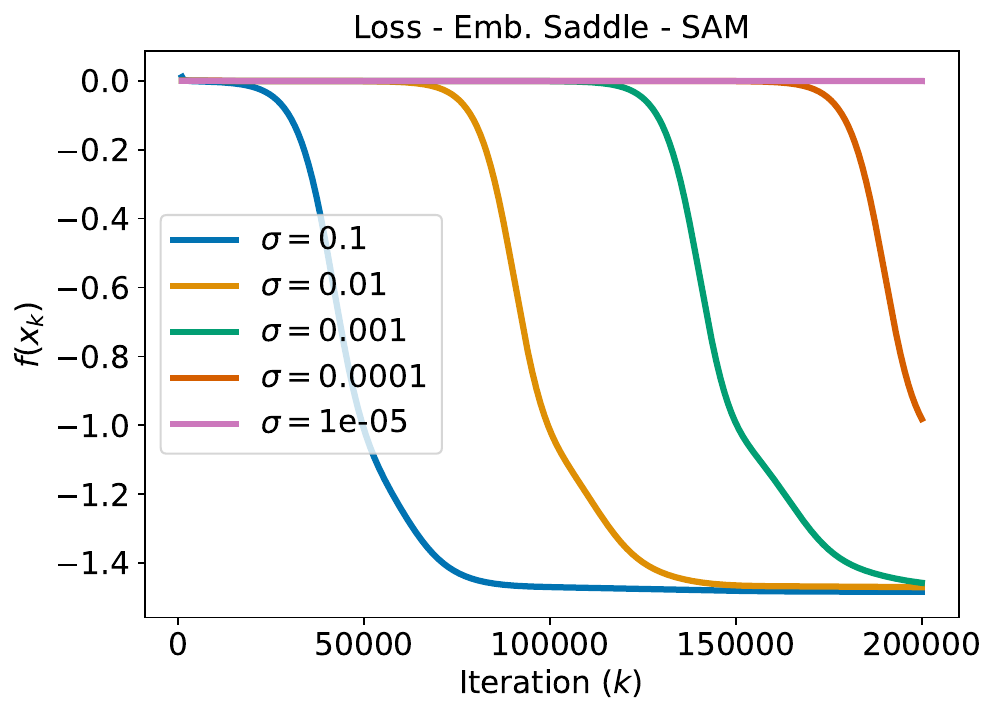} }}%
    \subfloat{{\includegraphics[width=0.24\linewidth]{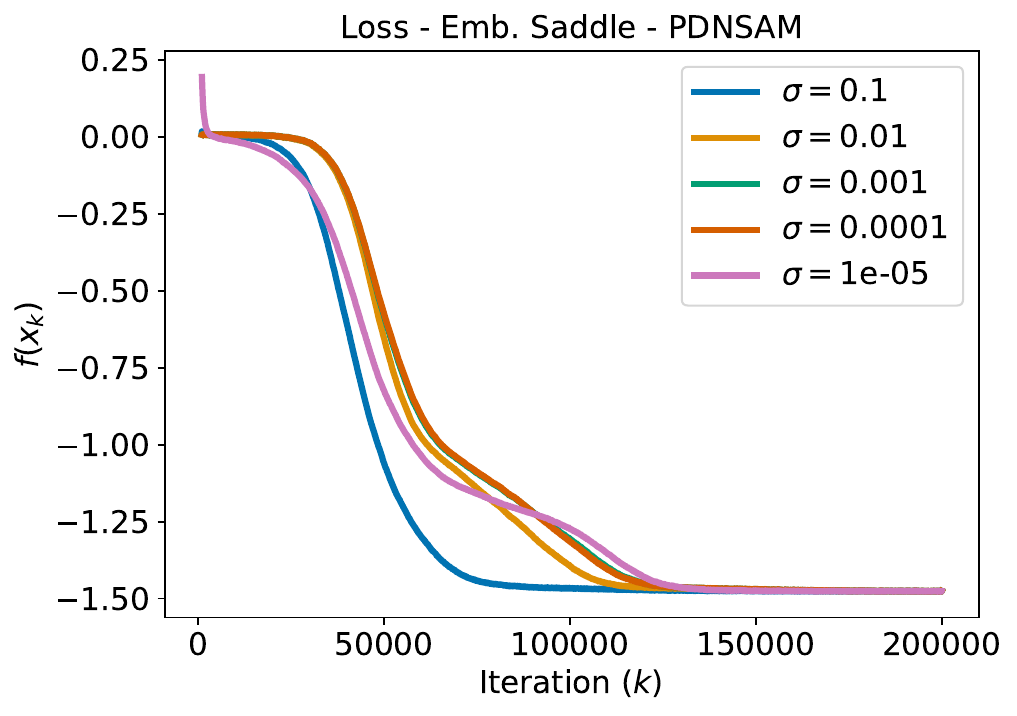} }} %
    \subfloat{{\includegraphics[width=0.24\linewidth]{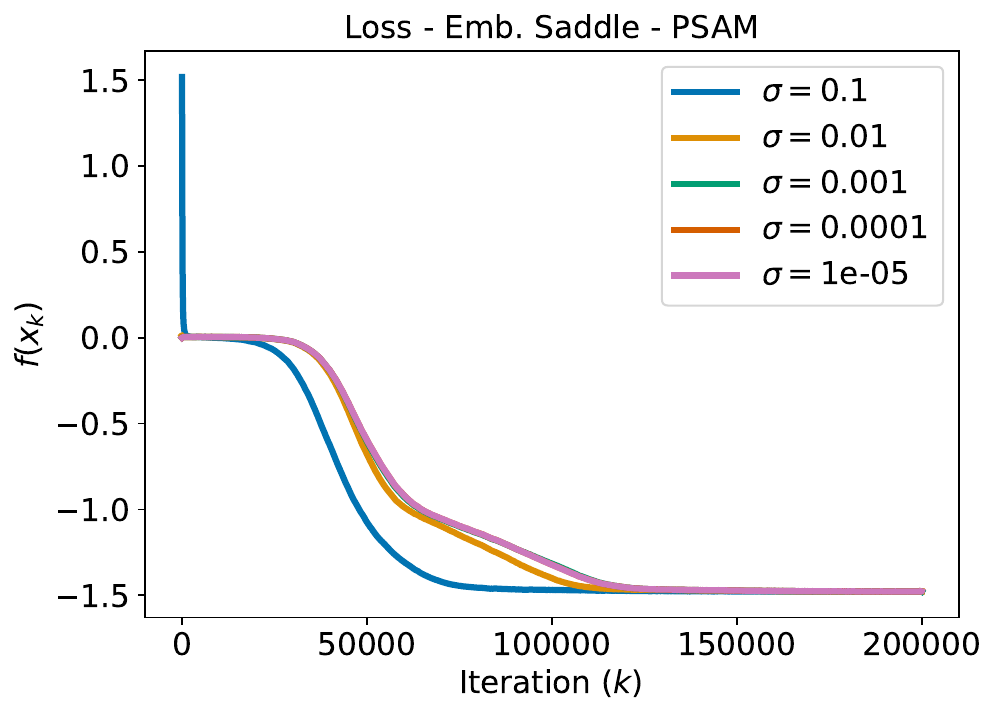} }}%
    \subfloat{{\includegraphics[width=0.24\linewidth]{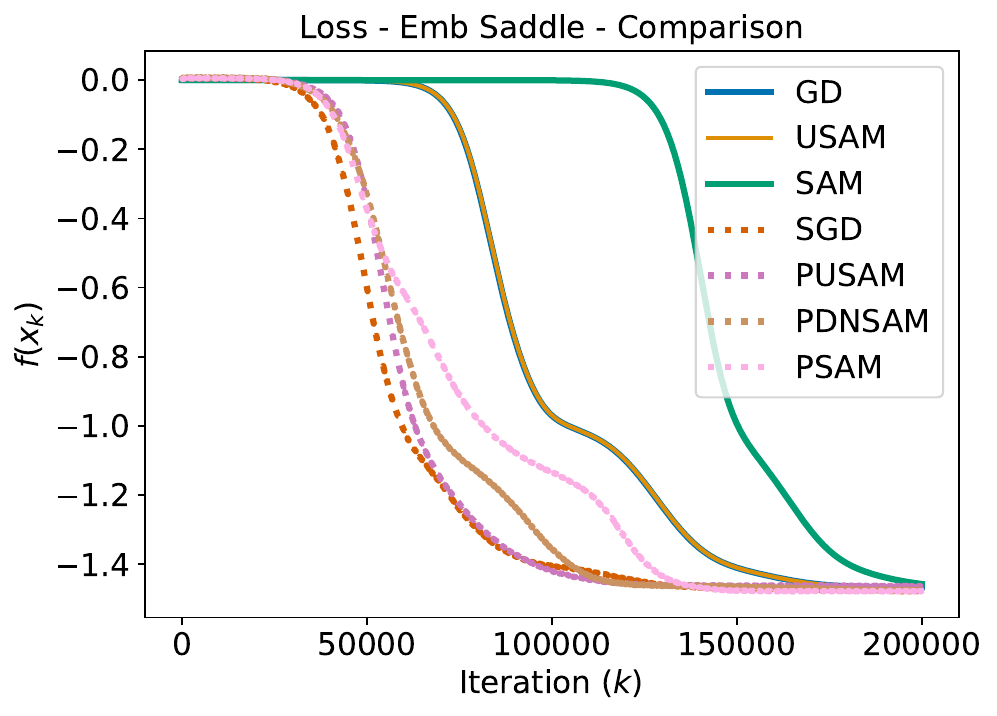} }}%

    \caption{Embedded Saddle - Left: SAM does not escape the saddle if it is too close to it. Center-Left: PDNSAM always escapes it, but more slowly if initialized closer to the origin. If extremely close, it recovers speed thanks to a volatility spike. Center-Right: Similarly to SAM, PSAM gets progressively slower the closer it gets initialized to the origin. Right: SAM is stuck while the other optimizers manage to escape. }%
    \label{sam:fig:SAM_EmbSaddle}%
\end{figure}

In this paragraph, we provide additional details regarding the Embedded Saddle experiment. In this experiment, we optimize a regularized quadratic $d$-dimensional landscape $L(x) = \frac{1}{2} x^{\top} H x + \lambda \sum_{i=1}^{d} x_{i}^4 $. As described in \citet{lucchi2022fractional}, if $H$ is not PSD, there is a saddle of the loss function around the origin and local minima away from it. We fix the Hessian $H \in \mathbb{R}^{400 \times 400}$ to be diagonal with random positive eigenvalues. To simulate a saddle, we flip the sign of the smallest $10$ eigenvalues. The regularization parameter is fixed at $\lambda=0.001$. We use $\eta = 0.005$, $\rho = \sqrt{\eta}$, run for $200000$ and average over $3$ runs. In Figure~\ref{sam:fig:SAM_EmbSaddle} we see the very same observations we had for the Autoencoder.

\begin{table}[!ht]
\centering
\begin{tabular}{|l|l|l|l|}
\hline Name  & Algorithm & Theorem for SDE \\
\hline SGD   & $x_{k+1} = x_k - \eta \nabla f_{\gamma_k}(x_k)$  & Theorem 1 \citep{li2017stochastic} \\

\hline SAM   & $x_{k+1}=x_k-\eta \nabla f_{\gamma_k}\left(x_k + \rho \frac{\nabla f_{\gamma_k}(x_k)}{\lVert \nabla f_{\gamma_k}(x_k) \rVert}\right)$ & Theorem~\ref{sam:thm:SAM_SDE_Insights} \\

\hline USAM  & $x_{k+1}=x_k-\eta \nabla f_{\gamma_k}\left(x_k + \rho \nabla f_{\gamma_k}(x_k) \right)$ & Theorem~\ref{sam:thm:USAM_SDE_Insights} \\

\hline DNSAM & $x_{k+1}=x_k-\eta \nabla f_{\gamma_k}\left(x_k + \rho \frac{\nabla f_{\gamma_k}(x_k)}{\lVert \nabla f_{\gamma_k}(x_k) \rVert}\right) $ & Not Available \\

\hline PGD   & $x_{k+1} = x_k - \eta \nabla f(x_k) + \eta Z$ & Theorem 1 \citep{li2017stochastic}\\

\hline PSAM  & $x_{k+1}=x_k-\eta \nabla f\left(x_k + \rho \frac{\nabla f(x_k) + Z}{\lVert \nabla f(x_k) + Z \rVert}\right) + \eta Z$ & Theorem~\ref{sam:thm:SAM_SDE_Simplified_Insights} \\

\hline PUSAM & $x_{k+1}=x_k-\eta \nabla f\left(x_k + \rho \nabla f(x_k) + Z \right) + \eta Z$ & Theorem~\ref{sam:thm:USAM_SDE_Simplified_Insights} \\

\hline PDNSAM & $x_{k+1}=x_k-\eta \nabla f\left(x_k + \rho \frac{\nabla f(x_k) + Z}{\lVert \nabla f(x_k) \rVert}\right) + \eta Z $ & Theorem~\ref{sam:thm:DNSAM_SDE_Insights} \\
\hline
\end{tabular}
\caption{Comparison of algorithms for methods analyzed in the chapter.
The learning rate is $\eta$, the radius is $\rho$, and $Z \sim \mathcal{N}(0, \Sigma)$ is the injected noise.}
\label{sam:table:AlgoComparison}
\end{table}

\begin{table}[!ht]
\centering
\begin{tabular}{|l|l|}
\hline Name  &  Drift Term  \\
\hline SGD   & $-\nabla f(x)$  \\

\hline SAM   & $-\nabla \left( f(x) + \rho \mathbb{E} \left[ \lVert \nabla f_{\gamma}(x) \rVert_2\right] \right)$ \\

\hline USAM  & $ - \nabla \left( f(x) + \frac{\rho}{2} \mathbb{E} \left[ \lVert \nabla f_{\gamma}(x) \rVert^2_2\right] \right)$ \\

\hline PGD   & $-\nabla f(x)$ \\

\hline PSAM  & $-\nabla \left( f(x) + \rho \mathbb{E} \left[ \lVert \nabla f_{\gamma}(x) \rVert_2\right] \right)$ \\

\hline PUSAM & $- \nabla \left( f(x) + \frac{\rho}{2} \lVert \nabla f(x) \rVert^2_2 \right)$ \\

\hline (P)DNSAM & $- \nabla \left( f(x) + \rho \lVert \nabla f(x) \rVert_2 \right)$ \\

\hline
\end{tabular}
\caption{Comparison of the drift terms of the SDEs for methods analyzed in the chapter. }
\label{sam:table:SDEComparisonDrift}
\end{table}

\begin{table}[!ht]
\centering
\resizebox{\textwidth}{!}{%
\begin{tabular}{|l|l|l|}
\hline Name  &  Diffusion Term & $\tilde{\Sigma}(x)$\TBstrut \\
\hline SGD   & $\sqrt{\eta}\left( \Sigma(x)\right)^{\frac{1}{2}}$ & \TBstrut\\

\hline SAM   & $\sqrt{\eta\left( \Sigma(x)+ \rho \left( \tilde{\Sigma}(x) + \tilde{\Sigma}(x) ^{\top} \right) \right)}$ & $\mathbb{E} \left[ \left( \nabla f\left(x\right) - \nabla f_{\gamma}\left(x\right) \right) \cdot \left( \E \left[\frac{H_{\gamma}(x)\nabla f_{\gamma}(x) }{\lVert \nabla f_{\gamma}(x) \rVert_2} \right]- \frac{H_{\gamma}(x)\nabla f_{\gamma}(x) }{\lVert \nabla f_{\gamma}(x) \rVert_2} \right)^{\top} \right] $ \TBstrut\\

\hline USAM  & $\sqrt{\eta\left( \Sigma(x)+ \rho \left( \tilde{\Sigma}(x) + \tilde{\Sigma}(x) ^{\top} \right) \right)}$ & $\mathbb{E} \left[ \left( \nabla f\left(x\right) - \nabla f_{\gamma}\left(x\right) \right) \left(\mathbb{E} \left[ H_{\gamma}(x) \nabla f_{\gamma}(x)\right] - H_{\gamma}(x) \nabla f_{\gamma}(x) \right)^{\top} \right] $\TBstrut\\

\hline PGD   & $\sqrt{\eta \Sigma(x)}$ & \TBstrut\\

\hline PSAM  & $\sqrt{\eta\left( \Sigma(x)+ \rho \left( \Bar{\Sigma}(x) + \Bar{\Sigma}(x) ^{\top} \right) \right)}$ &  $H(x) \mathbb{E} \left[ \left( \nabla f\left(x\right) - \nabla f_{\gamma}\left(x\right) \right) \cdot \left( \E \left[\frac{\nabla f_{\gamma}(x) }{\lVert \nabla f_{\gamma}(x) \rVert_2} \right]- \frac{\nabla f_{\gamma}(x) }{\lVert \nabla f_{\gamma}(x) \rVert_2} \right)^{\top} \right]$\TBstrut\\

\hline PUSAM & $\left(I_d+ \rho H(x) \right)\left(\eta \Sigma\left(x\right)\right)^{1 / 2}$ &\TBstrut\\

\hline (P)DNSAM &  $ \left( I_d + \rho \frac{H(x)}{\lVert \nabla f(x) \rVert_2} \right) \left(\eta \Sigma(x)\right)^{\frac{1}{2}}$ & \TBstrut\\

\hline
\end{tabular}%
}
\caption{Comparison of the diffusion terms of SDEs for methods analyzed in the chapter. The matrix $\Sigma(x)$ is equal to $\Sigma(x)^{\text{SGD}}$ and $H(x)=\nabla^2 f(x)$.}
\label{sam:table:SDEComparisonDiff}
\end{table}

\chapter{Appendix for Chapter~\ref{chap:minimax}: Minimax}
\label{app:minimax}

\section{Theoretical Framework - SDEs}\label{mm:sec:theor}

The weak-approximation machinery used in this appendix is centralized in Appendix~\ref{app:weak_approximation_framework}: the polynomial-growth $\bigO(\eta^p)$ convention is stated in Eq.~\ref{app:eq:polynomial_growth_big_o}, the one-step moment expansion for small-noise SDEs is Lemma~\ref{app:lem:small_noise_sde_moments}, and the local-to-global weak-approximation theorem is Theorem~\ref{app:thm:milstein_moment_matching}.  

\subsection{Formal Derivation - SGDA} \label{mm:sec:formal_SGDA}
In this subsection, we provide the first formal derivation of an SDE model for SGDA. Let us consider the stochastic process $ Z_t \in \mathbb{R}^{2d} $ defined as the solution of
\begin{equation}\label{mm:eq:SGDA_SDE}
d Z_t = - \eta_t \circ F \left( Z_t \right) dt + \sqrt{\eta} (\eta_t 1^{\top}) \circ \sqrt{\Sigma\left( Z_t \right)}d W_{t},
\end{equation}
where
\begin{align} \label{mm:eq:SGDA_sigma_star}
 \Sigma(z):=\E \left[ \left(F \left(z\right) - F_{\gamma}\left(z\right) \right)\left( F\left(z\right) - F_{\gamma}\left(z\right) \right)^{\top} \right],
\end{align}
and the $\circ$ symbol represents the Hadamard product. The following theorem guarantees that such a process is a $1$-order SDE of the discrete-time algorithm of SGDA
\begin{equation}\label{mm:eq:SGDA_Discr_Update_ext}
    z_{k+1}=z_k-\eta  \eta_k \circ  F_{\gamma_k}\left(z_k \right)
\end{equation}
with $ z_0 := z = (x,y) \in \mathbb{R}^d \times \mathbb{R}^d $, which is an extension of~\ref{mm:eq:SGDA_Discr_Update}.
\begin{mybox}{gray}
\begin{theorem}[Stochastic modified equations] \label{mm:thm:SGDA_SDE}
Let $0<\eta<1, T>0$ and set $N=\lfloor T / \eta\rfloor$. Let $ z_k \in \mathbb{R}^{2d}, 0 \leq k \leq N$ denote a sequence of SGDA iterations defined by Eq.~\ref{mm:eq:SGDA_Discr_Update_ext}. Consider the stochastic process $Z_t$ defined in Eq.~\ref{mm:eq:SGDA_SDE} and fix some test function $g \in G$ and suppose that $g$ and its partial derivatives up to order 6 belong to $G$.

Then, under Assumption~\ref{app:ass:regularity_f}, there exists a constant $ C>0 $ independent of $ \eta $ such that for all $ k=0,1, \ldots, N $, we have

$$
\left|\E g\left(Z_{k \eta}\right)-\E g\left(z_k\right)\right| \leq C \eta .
$$

That is, the SDE \eqref{mm:eq:SGDA_SDE} is an order $ 1 $ weak approximation of the SGDA iterations \eqref{mm:eq:SGDA_Discr_Update_ext}.
\end{theorem}
\end{mybox}

\begin{mybox}{gray}
\begin{lemma} \label{mm:lemma:SGDA_SDE}
Under the assumptions of Theorem~\ref{mm:thm:SGDA_SDE}, let $ 0<\eta<1 $ and consider $ z_k, k \geq 0 $ satisfying the SGDA iterations
$$
z_{k+1}=z_k-\eta  \eta_k \circ  F_{\gamma_k}\left(z_k \right)
$$
with $ z_0 := z = (x,y) \in \mathbb{R}^d \times \mathbb{R}^d $. From the definition the one-step difference $ \bar{\Delta}=z_1-z $, then we have

\begin{enumerate}
\item $ \E \bar{\Delta}_{i}=- \eta^i_0 F_i \eta \quad \forall i = 1, \ldots,2d$;
\item $ \E \bar{\Delta}_{i} \bar{\Delta}_{j}= \eta^i_0 \eta^j_0 F_i  F_j  \eta^2 + \eta^i_0 \eta^j_0 \Sigma_{(i j)} \eta^2 \quad \forall i,j = 1, \ldots,2d$;
\item $\E \prod_{j=1}^s \Bar{\Delta}_{i_j} =\mathcal{O}\left(\eta^3\right) \quad \forall s \geq 3, \quad i_j \in \{ 1, \ldots, 2d\}$.
\end{enumerate}
All the functions above are evaluated at $ z $.
\end{lemma}
\end{mybox}

\begin{proof}[Proof of Lemma~\ref{mm:lemma:SGDA_SDE}]

First of all, we have that by definition

\begin{equation}
    \E \left[ z_1- z \right] = - \eta \eta_0 \circ F(z),
\end{equation}
which implies
\begin{equation}
    \E \bar{\Delta}_{i}=- \eta^i_0 F_i \left( z \right) \eta \quad \forall i = 1, \ldots,2d.
\end{equation}

Second, we have that by definition

\begin{align}
    \E \left[ \left(z_1- z\right)\left(z_1- z\right)^\top \right] & = \eta^2 \eta_0 \circ F(z) F(z)^{\top} \circ \eta_0^{\top}  + \eta^2  \E \left[ \eta_0 \circ \left( F(z) - F_{\gamma}(z)\right)\left( F(z) - F_{\gamma}(z)\right)^{\top} \circ \eta_0^{\top} \right] \nonumber \\ 
    & = \eta^2 \eta_0 \circ F(z) F(z)^{\top}  \circ \eta_0^{\top}+ \eta^2 (\eta_0 1^{\top}) \circ \Sigma(z) \circ (\eta_0 1^{\top})^{\top},
\end{align}
which implies that

\begin{equation}
    \E \bar{\Delta}_{i} \bar{\Delta}_{j}=\eta^i_0 \eta^j_0 F_i \left( z \right) F_j \left( z \right) \eta^2 + \eta^i_0 \eta^j_0  \Sigma_{(i j)}\left( z \right) \eta^2 \quad \forall i,j = 1, \ldots,2d.
\end{equation}
Finally, by definition

\begin{equation}
    \E \prod_{j=1}^s \Bar{\Delta}_{i_j} =\mathcal{O}\left(\eta^3\right) \quad \forall s \geq 3, \quad i_j \in \{ 1, \ldots, 2d\},
\end{equation}
which concludes our proof.
\end{proof}

\begin{proof}[Proof of Theorem~\ref{mm:thm:SGDA_SDE}] 
\label{mm:proof:SGDA_SDE}
To prove this result, all we need to do is check the conditions in Theorem~\ref{app:thm:milstein_moment_matching}. As we apply Lemma~\ref{app:lem:small_noise_sde_moments}, we make the following choices:

\begin{itemize}
\item $b(z)= - \eta_t \circ F(z)$;
\item $\sigma(z) = (\eta_t 1^{\top}) \circ \sqrt{\Sigma(z)}$.
\end{itemize}
First of all, we notice that $\forall i = 1, \ldots, 2d$, it holds that

\begin{itemize}
\item $\E \bar{\Delta}_{i} \overset{\text{1. Lemma~\ref{mm:lemma:SGDA_SDE}}}{=}- \eta^i_0 F_i \left( z \right) \eta$;
\item $ \E \Delta_{i} \overset{\text{1. Lemma~\ref{app:lem:small_noise_sde_moments}}}{=} - \eta^i_0 F_i \left( z \right) \eta +\mathcal{O}\left(\eta^2\right)$.
\end{itemize}
Therefore, we have that for some $K_1(z) \in G$,
\begin{equation}\label{mm:eq:SGDA_cond1}
\left|\E \Delta_{i}-\E \bar{\Delta}_{i}\right| \leq K_1(z) \eta^{2}, \quad \forall i = 1, \ldots,2d.
\end{equation}
Additionally, we notice that $\forall i,j = 1, \ldots, d$, it holds that

\begin{itemize}
\item $ \E \bar{\Delta}_{i} \bar{\Delta}_{j} \overset{\text{2. Lemma~\ref{mm:lemma:SGDA_SDE}}}{=}\eta^i_0 \eta^j_0 F_i \left( z \right) F_j \left( z \right) \eta^2 + \eta^i_0 \eta^j_0 \Sigma_{(i j)}\left( z \right) \eta^2$;
\item $ \E \Delta_{i} \Delta_{j} \overset{\text{2. Lemma~\ref{app:lem:small_noise_sde_moments}}}{=}\eta^i_0 \eta^j_0 F_i \left( z \right) F_j \left( z \right) \eta^2 + \eta^i_0 \eta^j_0 \Sigma_{(i j)}\left( z \right) \eta^2 + \mathcal{O}\left(\eta^3 \right)$.
\end{itemize}
Therefore, we have that for some $K_2(z) \in G$,
\begin{equation}\label{mm:eq:SGDA_cond2}
\left|\E \Delta_{i} \Delta_{j} - \E \bar{\Delta}_{i} \bar{\Delta}_{j}\right| \leq K_2(z) \eta^{2}, \quad \forall i,j = 1, \ldots, 2d.
\end{equation}
Additionally, we notice that $\forall s \geq 3, \forall i_j \in \{1, \ldots, 2d \}$, it holds that

\begin{itemize}
\item $ \E \prod_{j=1}^s \bar{\Delta}_{i_j}\overset{\text{3. Lemma~\ref{mm:lemma:SGDA_SDE}}}{=}\mathcal{O}\left(\eta^3\right)$;
\item $ \E \prod_{j=1}^s \Delta_{i_j}\overset{\text{3. Lemma~\ref{app:lem:small_noise_sde_moments}}}{=}\mathcal{O}\left(\eta^3\right)$.
\end{itemize}
Therefore, we have that for some $K_3(z) \in G$,
\begin{equation}\label{mm:eq:SGDA_cond3}
\left|\E \prod_{j=1}^s \Delta_{i_j}-\E \prod_{j=1}^s \bar{\Delta}_{i_j}\right| \leq K_3(z) \eta^{2}.
\end{equation}
Additionally, for some $K_4(z) \in G$, $\forall i_j \in \{1, \ldots, d \}$,
\begin{equation} \label{mm:eq:SGDA_cond4}
\E \prod_{j=1}^{ 3}\left|\bar{\Delta}_{\left(i_j\right)}\right| \overset{\text{3. Lemma~\ref{mm:lemma:SGDA_SDE}}}{\leq}K_4(z) \eta^{2}.
\end{equation}
To conclude, Eq.~\ref{mm:eq:SGDA_cond1}, Eq.~\ref{mm:eq:SGDA_cond2}, Eq.~\ref{mm:eq:SGDA_cond3}, and Eq.~\ref{mm:eq:SGDA_cond4} allow us to conclude the proof.
\end{proof}

\begin{mybox}{gray}
\begin{corollary}\label{mm:thm:SGDA_SDE_Simplified}
Let us take the same assumptions as Theorem~\ref{mm:thm:SGDA_SDE}. Additionally, let us assume that stochastic gradients can be written as $\nabla_x f_{\gamma}(z) = \nabla_x f(z) + U^x$ and $\nabla_y f_{\gamma}(z) = \nabla_y f(z) + U^y$ such that $U^x$ and $U^y$ are independent noises that do not depend on $z$, whose expectation is $0$, and whose covariance matrix is $\Sigma$. For $\eta_t = \mathbf{1}$, the SDE \eqref{mm:eq:SGDA_SDE} becomes
\begin{align}\label{mm:eq:SGDA_SDE_Simplified}
& d X_t = - \nabla_{x} f \left( Z_t \right) dt + \sqrt{\eta\Sigma}d W^{x}_{t}, \\
& d Y_t = + \nabla_{y} f \left( Z_t \right) dt + \sqrt{\eta\Sigma} d W^{y}_{t}. \nonumber 
\end{align}
\end{corollary}
\end{mybox}

\begin{proof}[Proof of Corollary~\ref{mm:thm:SGDA_SDE_Simplified}]
It follows directly by the independence of the noise, the definition of the scheduler, and the definition of the covariance matrix.
\end{proof}

\subsection{Formal Derivation - SEG} \label{mm:sec:formal_SEG}
In this subsection, we provide the first formal derivation of an SDE model for SEG. Before presenting the proof, we introduce some notation. Let $\bgamma := (\gamma^1,\gamma^2)$, $\bar F_{\bgamma}(z) := \nabla F_{\gamma^1}(z) F_{\gamma^2}(z)$, and $\bar F(z):=\E[\bar F_{\bgamma}(z)]$ be its expectation. We denote the noise in $\bar F$ as $\bar \xi_{\bgamma}(z) := \bar F_{\bgamma}(z) -\bar F(z)$.

Let us consider the stochastic process $ Z_t \in \mathbb{R}^{2d} $ defined as the solution of
\begin{equation}\label{mm:eq:SEG_SDE}
d Z_t = - F^{\seg}\left( Z_t \right) dt+ \sqrt{\eta\Sigma^{\seg}\left( Z_t \right)}d W_{t},
\end{equation}
with
\begin{align}
    & F^{\seg}(z):= F(z) - \rho \bar F(z),\\
    & \Sigma^{\seg}(z) := \Sigma(z) +\rho\left[\bar \Sigma(z) + \bar \Sigma(z)^\top\right],
\end{align}
where $\bar{\Sigma}(z)$ is defined as
\begin{align} \label{mm:eq:SEG_sigma_star}
\E\left[\xi_{\gamma^1}(z)\bar \xi_{\bgamma}(z)^\top \right] = \E \left[ \left( F\left(z\right) - F_{\gamma^1}\left(z\right) \right) \left(\E \left[ \nabla F_{\gamma^1}(z) F_{\gamma^2}(z) \right] - \nabla F_{\gamma^1}(z) F_{\gamma^2}(z) \right)^{\top} \right].
\end{align}

\begin{mybox}{gray}
\begin{theorem}[Stochastic modified equations] \label{mm:thm:SEG_SDE}
Let $0<\eta<1, T>0$ and set $N=\lfloor T / \eta\rfloor$. Let $ z_k \in \mathbb{R}^{2d}, 0 \leq k \leq N$ denote a sequence of SEG iterations defined by Eq.~\ref{mm:eq:SEG_Discr_Update}. Additionally, let us take
\begin{equation}\label{mm:eq:SEG_rho_theta_half}
\rho = \mathcal{O}\left(\sqrt{\eta}\right).
\end{equation}

Consider the stochastic process $Z_t$ defined in Eq.~\ref{mm:eq:SEG_SDE} and fix some test function $g \in G$ and suppose that $g$ and its partial derivatives up to order 6 belong to $G$.

Then, under Assumption~\ref{app:ass:regularity_f}, there exists a constant $ C>0 $ independent of $ \eta $ such that for all $ k=0,1, \ldots, N $, we have

$$
\left|\E g\left(Z_{k \eta}\right)-\E g\left(z_k\right)\right| \leq C \eta .
$$

That is, the SDE \eqref{mm:eq:SEG_SDE} is an order $ 1 $ weak approximation of the SEG iterations \eqref{mm:eq:SEG_Discr_Update}.
\end{theorem}
\end{mybox}

\begin{mybox}{gray}
\begin{lemma} \label{mm:lemma:SEG_SDE}
Under the assumptions of Theorem~\ref{mm:thm:SEG_SDE}, let $ 0<\eta<1 $ and consider $ z_k, k \geq 0 $ satisfying the SEG iterations \eqref{mm:eq:SEG_Discr_Update}
\begin{equation}
    \left[\begin{array}{l} x_{k+1} \\ y_{k+1} \end{array}\right] = \left[\begin{array}{l} x_{k} \\ y_{k} \end{array}\right] - \eta \left[\begin{array}{l} + \nabla_{x} f_{\gamma^1_k} \left( x_{k} - \rho \nabla_{x} f_{\gamma^2_k} \left(x_{k}, y_{k} \right), y_{k} + \rho \nabla_{y} f_{\gamma^2_k} \left(x_{k}, y_{k} \right) \right) \\ - \nabla_{y} f_{\gamma^1_k} \left( x_{k} - \rho \nabla_{x} f_{\gamma^2_k} \left(x_{k}, y_{k} \right), y_{k} + \rho \nabla_{y} f_{\gamma^2_k} \left(x_{k}, y_{k} \right) \right) \end{array}\right]
\end{equation}
with $ z_0 := z = (x,y) \in \mathbb{R}^d \times \mathbb{R}^d $. From the definition the one-step difference $ \bar{\Delta}=z_1-z $, then we have

\begin{enumerate}
\item $ \E \bar{\Delta}_{i}= - F^{\seg}_i \eta + \mathcal{O}\left( \eta^2\right)  \quad \forall i = 1, \ldots,2d$;
\item $ \E \bar{\Delta}_{i} \bar{\Delta}_{j}= F^{\seg}_i F^{\seg}_j \eta^2 + \Sigma^{\seg}_{(i j)} \eta^2 + \mathcal{O}\left( \eta^3\right)  \quad \forall i,j = 1, \ldots,2d$;
\item $\E \prod_{j=1}^s \Bar{\Delta}_{i_j} =\mathcal{O}\left(\eta^3\right) \quad \forall s \geq 3, \quad i_j \in \{ 1, \ldots, 2d\}$.
\end{enumerate}
All the functions above are evaluated at $ z $.
\end{lemma}
\end{mybox}

\begin{proof}[Proof of Lemma~\ref{mm:lemma:SEG_SDE}]

First of all, we have that by definition and using a Taylor expansion,
\begin{align}
    x_{k+1} & = x_k - \eta \nabla_{x} f_{\gamma^1_k} \left( x_{k} - \rho \nabla_{x} f_{\gamma^2_k} \left(x_{k}, y_{k} \right), y_{k} + \rho \nabla_{y} f_{\gamma^2_k} \left(x_{k}, y_{k} \right) \right)  \\
    & = x_k - \eta \nabla_{x} f_{\gamma^1_k} \left( x_{k}, y_{k} \right) + \eta \rho \nabla^2_{xx} f_{\gamma^1_k} \left( x_{k}, y_{k} \right) \nabla_{x} f_{\gamma^2_k} \left(x_{k}, y_{k} \right) - \eta \rho \nabla^2_{xy} f_{\gamma^1_k} \left( x_{k}, y_{k} \right) \nabla_{y} f_{\gamma^2_k} \left(x_{k}, y_{k} \right) \nonumber \\
 & + \mathcal{O}\left(\eta \rho^2 \right) \nonumber ,
\end{align}
and
\begin{align}
    y_{k+1} & = y_k + \eta \nabla_{y} f_{\gamma^1_k} \left( x_{k} -  \rho \nabla_{x} f_{\gamma^2_k} \left(x_{k}, y_{k} \right), y_{k} + \rho \nabla_{y} f_{\gamma^2_k} \left(x_{k}, y_{k} \right) \right) \\
    & = y_k + \eta \nabla_{y} f_{\gamma^1_k} \left( x_{k}, y_{k} \right) - \eta \rho \nabla^2_{xy} f_{\gamma^2_k} \left( x_{k}, y_{k} \right) \nabla_{x} f_{\gamma^2_k} \left(x_{k}, y_{k} \right)  \nonumber \\
 &+ \eta \rho \nabla^2_{yy} f_{\gamma_k} \left( x_{k}, y_{k} \right) \nabla_{y} f_{\gamma_k} \left(x_{k}, y_{k} \right) + \mathcal{O}\left(\eta \rho^2 \right) \nonumber .
\end{align}
Therefore
\begin{align}
    z_{1} & = z - \eta F_{\gamma^1}(z) + \eta \rho \nabla F_{\gamma^1}(z) F_{\gamma^2}(z) + \mathcal{O}\left(\eta^2 \right),
\end{align}
which implies that

\begin{align}
    \E \left[z_{1}-z \right] & = -\eta F(z) + \eta \rho \E \left[ \nabla F_{\gamma^1}(z) F_{\gamma^2}(z) \right] + \mathcal{O}\left(\eta^2 \right) \nonumber  \\
      & = z -\eta F^{\seg}\left( z \right)+ \mathcal{O}\left(\eta^2 \right),
\end{align}
where $F^{\seg}\left( z \right):=F(z) - \rho \E \left[ \nabla F_{\gamma^1}(z) F_{\gamma^2}(z) \right]$, which in turn implies that
\begin{equation}
     \E \bar{\Delta}_{i}=-F^{\seg}_i\left( z \right) \eta + \mathcal{O}\left( \eta^2\right)  \quad \forall i = 1, \ldots,2d.
\end{equation}

Second, we have that
\begin{align}
    \E \left[ \left(z_1- z\right)\left(z_1- z\right)^\top \right] & = \eta^2 \left[ \left(F^{\seg}(z) \right)\left(F^{\seg}(z) \right)^{\top} \right] \nonumber \\
    & + \eta^2\E \left[ \left( F(z) - F_{\gamma^1}(z)\right)\left( F(z) - F_{\gamma^1}(z)\right)^{\top} \right]  \nonumber \\
    & + \eta^2 \rho \left( \E \left[ \left( F\left(z\right) - F_{\gamma^1}\left(z\right) \right) \left(\E \left[ \nabla F_{\gamma^1}(z) F_{\gamma^2}(z) \right] - \nabla F_{\gamma^1}(z) F_{\gamma^2}(z) \right)^{\top} \right] \right)  \nonumber \\
    & + \eta^2 \rho \left( \E \left[ \left( F\left(z\right) - F_{\gamma^1}\left(z\right) \right) \left(\E \left[ \nabla F_{\gamma^1}(z) F_{\gamma^2}(z) \right] - \nabla F_{\gamma^1}(z) F_{\gamma^2}(z) \right)^{\top} \right] \right)^{\top} \nonumber \\
 & + \mathcal{O}\left( \eta^3\right) \nonumber  \\ 
    & = \eta^2 \left[ \left(F^{\seg}(z) \right)\left(F^{\seg}(z) \right)^{\top} \right] + \eta^2\Sigma^{\seg}(z) + \mathcal{O}\left( \eta^3\right),
\end{align}
which implies that

\begin{equation}
    \E \bar{\Delta}_{i} \bar{\Delta}_{j}= F^{\seg}_i\left( z \right) F^{\seg}_j\left( z \right) \eta^2 + \Sigma^{\seg}_{(i j)}\left( z \right) \eta^2 + \mathcal{O}\left( \eta^3\right)  \quad \forall i,j = 1, \ldots,2d.
\end{equation}

Finally, by definition
\begin{equation}
    \E \prod_{j=1}^s \Bar{\Delta}_{i_j} =\mathcal{O}\left(\eta^3\right) \quad \forall s \geq 3, \quad i_j \in \{ 1, \ldots, 2d\},
\end{equation}
which concludes our proof.
\end{proof}

\begin{proof}[Proof of Theorem~\ref{mm:thm:SEG_SDE}] 
\label{mm:proof:SEG_SDE}
To prove this result, all we need to do is check the conditions in Theorem~\ref{app:thm:milstein_moment_matching}. As we apply Lemma~\ref{app:lem:small_noise_sde_moments}, we make the following choices:

\begin{itemize}
\item $b(z)= - F^{\seg}(z)$;
\item $\sigma(z) =\Sigma^{\seg}(z)^{\frac{1}{2}}$.
\end{itemize}
First of all, we notice that $\forall i = 1, \ldots, 2d$, it holds that

\begin{itemize}
\item $\E \bar{\Delta}_{i} \overset{\text{1. Lemma~\ref{mm:lemma:SEG_SDE}}}{=}- F^{\seg}_i\left( z \right)  \eta + \mathcal{O}\left( \eta^2\right )$;
\item $ \E \Delta_{i} \overset{\text{1. Lemma~\ref{app:lem:small_noise_sde_moments}}}{=} - F^{\seg}_i\left( z \right)  \eta + \mathcal{O}\left( \eta^2\right )$.
\end{itemize}
Therefore, we have that for some $K_1(z) \in G$,
\begin{equation}\label{mm:eq:SEG_cond1}
\left|\E \Delta_{i}-\E \bar{\Delta}_{i}\right| \leq K_1(z) \eta^{2}, \quad \forall i = 1, \ldots,2d.
\end{equation}
Additionally, we notice that $\forall i,j = 1, \ldots, d$, it holds that
\begin{itemize}
\item $ \E \bar{\Delta}_{i} \bar{\Delta}_{j} \overset{\text{2. Lemma~\ref{mm:lemma:SEG_SDE}}}{=} F^{\seg}_i\left( z \right) F^{\seg}_j\left( z \right) \eta^2 + \Sigma^{\seg}_{(i j)}\left( z \right) \eta^2 + \mathcal{O}\left( \eta^3\right) $;
\item $ \E \Delta_{i} \Delta_{j} \overset{\text{2. Lemma~\ref{app:lem:small_noise_sde_moments}}}{=}F^{\seg}_i\left( z \right) F^{\seg}_j\left( z \right) \eta^2 + \Sigma^{\seg}_{(i j)}\left( z \right) \eta^2 + \mathcal{O}\left( \eta^3\right) $.
\end{itemize}
Therefore, we have that for some $K_2(z) \in G$,
\begin{equation}\label{mm:eq:SEG_cond2}
\left|\E \Delta_{i} \Delta_{j} - \E \bar{\Delta}_{i} \bar{\Delta}_{j}\right| \leq K_2(z) \eta^{2}, \quad \forall i,j = 1, \ldots, 2d.
\end{equation}
Additionally, we notice that $\forall s \geq 3, \forall i_j \in \{1, \ldots, 2d \}$, it holds that

\begin{itemize}
\item $ \E \prod_{j=1}^s \bar{\Delta}_{i_j}\overset{\text{3. Lemma~\ref{mm:lemma:SEG_SDE}}}{=}\mathcal{O}\left(\eta^3\right)$;
\item $ \E \prod_{j=1}^s \Delta_{i_j}\overset{\text{3. Lemma~\ref{app:lem:small_noise_sde_moments}}}{=}\mathcal{O}\left(\eta^3\right)$.
\end{itemize}
Therefore, we have that for some $K_3(z) \in G$,
\begin{equation}\label{mm:eq:SEG_cond3}
\left|\E \prod_{j=1}^s \Delta_{i_j}-\E \prod_{j=1}^s \bar{\Delta}_{i_j}\right| \leq K_3(z) \eta^{2}.
\end{equation}
Additionally, for some $K_4(z) \in G$, $\forall i_j \in \{1, \ldots, d \}$,
\begin{equation} \label{mm:eq:SEG_cond4}
\E \prod_{j=1}^{ 3}\left|\bar{\Delta}_{\left(i_j\right)}\right| \overset{\text{3. Lemma~\ref{mm:lemma:SEG_SDE}}}{\leq}K_4(z) \eta^{2}.
\end{equation}
Finally, Eq.~\ref{mm:eq:SEG_cond1}, Eq.~\ref{mm:eq:SEG_cond2}, Eq.~\ref{mm:eq:SEG_cond3}, and Eq.~\ref{mm:eq:SEG_cond4} allow us to conclude the proof.

\end{proof}

\begin{mybox}{gray}
\begin{corollary}\label{mm:thm:SEG_SDE_Simplified_SameSample}
Let us take the same assumptions as Theorem~\ref{mm:thm:SEG_SDE}. Additionally, let us assume that $\gamma^1=\gamma^2=\gamma$, the stochastic gradients can be written as $\nabla_x f_{\gamma}(z) = \nabla_x f(z) + U^x$ and $\nabla_y f_{\gamma}(z) = \nabla_y f(z) + U^y$ such that $U^x$ and $U^y$ are independent noises that do not depend on $z$, whose expectation is $0$, and whose covariance matrix is $\Sigma$. Therefore, the SDE \eqref{mm:eq:SEG_SDE} is
\begin{align}\label{mm:eq:SEG_SDE_Simplified_SameSample}
d Z_{t} & = -F(Z_{t}) + \rho \nabla F(Z_{t}) F(Z_{t}) dt + \sqrt{\eta} \left(\mathbf{I}_{2d} - \rho \nabla F\left( Z_{t} \right) \right) \sqrt{\Sigma}  d W_t.
\end{align}
\end{corollary}
\end{mybox}

\begin{proof}[Proof of Corollary~\ref{mm:thm:SEG_SDE_Simplified_SameSample}]
First of all, we notice that
\begin{align}
 F(z) - \rho \E \left[ \nabla F_{\gamma}(z) F_{\gamma}(z) \right]
& = F(z) - \rho \E \left[ \nabla F(z) F_{\gamma}(z) \right] \nonumber  \\
& = F(z) - \rho \nabla F(z) F(z).
\end{align}
Second, based on our assumption of the noise structure, we can rewrite Eq.~\ref{mm:eq:SEG_sigma_star} of the matrix $ \Sigma^{\seg}$ as
\begin{align}
   \Sigma^{\seg} & =  \eta^2\E \left[ \left( F(z) - F_{\gamma}(z)\right)\left( F(z) - F_{\gamma}(z)\right)^{\top} \right] \nonumber  \\
   & + \eta^2 \rho \left( \E \left[ \left( F\left(z\right) - F_{\gamma}\left(z\right) \right) \left(\E \left[ \nabla F_{\gamma}(z) F_{\gamma}(z) \right] - \nabla F_{\gamma}(z) F_{\gamma}(z) \right)^{\top} \right] \right) \nonumber  \\
    & + \eta^2 \rho \left( \E \left[ \left( F\left(z\right) - F_{\gamma}\left(z\right) \right) \left(\E \left[ \nabla F_{\gamma}(z) F_{\gamma}(z) \right] - \nabla F_{\gamma}(z) F_{\gamma}(z) \right)^{\top} \right] \right)^{\top} + \mathcal{O}\left( \eta^3\right) \nonumber  \\ 
    & =  \eta^2\E \left[ \left( F(z) - F_{\gamma}(z)\right)\left( F(z) - F_{\gamma}(z)\right)^{\top} \right] \nonumber  \\
   & + \eta^2 \rho \left( \E \left[ \left( F\left(z\right) - F_{\gamma}\left(z\right) \right) \left(\E \left[ \nabla F(z) F_{\gamma}(z) \right] - \nabla F(z) F_{\gamma}(z) \right)^{\top} \right] \right) \nonumber  \\
    & + \eta^2 \rho \left( \E \left[ \left( F\left(z\right) - F_{\gamma}\left(z\right) \right) \left(\E \left[ \nabla F(z) F_{\gamma}(z) \right] - \nabla F(z) F_{\gamma}(z) \right)^{\top} \right] \right)^{\top} + \mathcal{O}\left( \eta^3\right) \nonumber  \\ 
   &  =  \eta^2 \left(\Sigma  + \rho  \Sigma \nabla F\left( z \right)^{\top} + \rho \nabla F\left( z \right) \Sigma  \right) +  \mathcal{O}\left( \eta^3\right).
\end{align}
By observing that $(\mathbf{I}_{2d}-\rho \nabla F\left( z \right)) \sqrt{\Sigma}\sqrt{\Sigma} (\mathbf{I}_{2d}-\rho \nabla F\left( z \right)^{\top}) =\Sigma  + \rho \Sigma \nabla F\left( z \right)^{\top} + \rho \nabla F\left( z \right) \Sigma + \mathcal{O}\left( \eta\right)$, we conclude the proof.
\end{proof}
\begin{mybox}{gray}
\begin{corollary}\label{mm:thm:SEG_SDE_Simplified_IndepSample}
Let us take the same assumptions as Theorem~\ref{mm:thm:SEG_SDE}. Additionally, let us assume that $\gamma^1$ and $\gamma^2$, are independent and the stochastic gradients can be written as $\nabla_x f_{\gamma^i}(z) = \nabla_x f(z) + U_x^i$ and $\nabla_y f_{\gamma^i}(z) = \nabla_y f(z) + U_y^i$ such that $U_x^i$ and $U_y^i$ are independent noises that do not depend on $z$, whose expectation is $0$, and whose covariance matrix is $\Sigma$. Therefore, the SDE \eqref{mm:eq:SEG_SDE} is
\begin{align}\label{mm:eq:SEG_SDE_Simplified_IndepSample}
d Z_{t} & = -F(Z_{t}) + \rho \nabla F(Z_{t}) F(Z_{t}) dt + \sqrt{\eta\Sigma}  d W_t.
\end{align}
\end{corollary}
\end{mybox}
\begin{proof}[Proof of Corollary~\ref{mm:thm:SEG_SDE_Simplified_IndepSample}]
First of all, we notice that
\begin{align}
 F(z) - \rho \E \left[ \nabla F_{\gamma^1}(z) F_{\gamma^2}(z) \right]  = F(z) - \rho \nabla F(z) F(z).
\end{align}
Second, based on our assumption of the noise structure, we can rewrite Eq.~\ref{mm:eq:SEG_sigma_star} of the matrix $ \Sigma^{\seg}$ as
\begin{align}
   \Sigma^{\seg} &  =  \eta^2\E \left[ \left( F(z) - F_{\gamma^1}(z)\right)\left( F(z) - F_{\gamma^1}(z)\right)^{\top} \right] \nonumber  \\
   & + \eta^2 \rho \left( \E \left[ \left( F\left(z\right) - F_{\gamma^1}\left(z\right) \right) \left(\nabla F(z) F(z) - \nabla F_{\gamma^1}(z) F_{\gamma^2}(z) \right)^{\top} \right] \right)  \nonumber \\
    & + \eta^2 \rho \left( \E \left[ \left( F\left(z\right) - F_{\gamma^1}\left(z\right) \right) \left(\nabla F(z) F(z) - \nabla F_{\gamma^1}(z) F_{\gamma^2}(z) \right)^{\top} \right] \right)^{\top} + \mathcal{O}\left( \eta^3\right) \nonumber  \\ 
    &  = \eta^2\E \left[ \left( F(z) - F_{\gamma^1}(z)\right)\left( F(z) - F_{\gamma^1}(z)\right)^{\top} \right] \nonumber  \\
   & + \eta^2 \rho \left( \E \left[ \left( F\left(z\right) - F_{\gamma^1}\left(z\right) \right) \left(\nabla F(z) F(z) - \nabla F(z) F_{\gamma^2}(z) \right)^{\top} \right] \right)  \nonumber \\
    & + \eta^2 \rho \left( \E \left[ \left( F\left(z\right) - F_{\gamma^1}\left(z\right) \right) \left(\nabla F(z) F(z) - \nabla F(z) F_{\gamma^2}(z) \right)^{\top} \right] \right)^{\top} + \mathcal{O}\left( \eta^3\right) \nonumber  \\ 
    & =  \eta^2 \Sigma +  \mathcal{O}\left( \eta^3\right),
\end{align}
which concludes the proof.

\end{proof}

\subsubsection{Continuous-time SEG is equivalent to SGDA if \texorpdfstring{$\rho = \mathcal{O}(\eta)$}{Lg}}
In this subsection, we provide a formal proof that if $\rho = \mathcal{O}(\eta)$, the first-order weak approximation of SEG is the same as that of SGDA. This is consistent with the ODE literature on ODEs for these models \citep{chavdarova2021last,lu2022sr}.

We will consider the stochastic process $ Z_t \in \mathbb{R}^{2d} $ defined as the solution of
\begin{equation}\label{mm:eq:SEG_SDE_small_rho}
d Z_t = - F \left( Z_t \right) dt + \sqrt{\eta\Sigma}d W_{t}.
\end{equation}

\begin{mybox}{gray}
\begin{theorem}[Stochastic modified equations] \label{mm:thm:SEG_SDE_small_rho}
Let $0<\eta<1, T>0$ and set $N=\lfloor T / \eta\rfloor$. Let $ z_k \in \mathbb{R}^{2d}, 0 \leq k \leq N$ denote a sequence of SEG iterations defined by Eq.~\ref{mm:eq:SEG_Discr_Update}. Additionally, let us take
\begin{equation}\label{mm:eq:SEG_rho_theta}
\rho = \mathcal{O}\left(\eta\right).
\end{equation}

Consider the stochastic process $Z_t$ defined in Eq.~\ref{mm:eq:SEG_SDE_small_rho} and fix some test function $g \in G$ and suppose that $g$ and its partial derivatives up to order 6 belong to $G$.

Then, under Assumption~\ref{app:ass:regularity_f}, there exists a constant $ C>0 $ independent of $ \eta $ such that for all $ k=0,1, \ldots, N $, we have

$$
\left|\E g\left(Z_{k \eta}\right)-\E g\left(z_k\right)\right| \leq C \eta .
$$

That is, the SDE \eqref{mm:eq:SEG_SDE_small_rho} is an order $ 1 $ weak approximation of the SEG iterations \eqref{mm:eq:SEG_Discr_Update}.
\end{theorem}
\end{mybox}

\begin{mybox}{gray}
\begin{lemma} \label{mm:lemma:SEG_SDE_small_rho}
Under the assumptions of Theorem~\ref{mm:thm:SEG_SDE_small_rho}, let $ 0<\eta<1 $ and consider $ z_k, k \geq 0 $ satisfying the SEG iterations \eqref{mm:eq:SEG_Discr_Update}
\begin{equation}
    \left[\begin{array}{l} x_{k+1} \\ y_{k+1} \end{array}\right] = \left[\begin{array}{l} x_{k} \\ y_{k} \end{array}\right] - \eta \left[\begin{array}{l} + \nabla_{x} f_{\gamma^1_k} \left( x_{k} - \rho \nabla_{x} f_{\gamma^2_k} \left(x_{k}, y_{k} \right), y_{k} + \rho \nabla_{y} f_{\gamma^2_k} \left(x_{k}, y_{k} \right) \right) \\ - \nabla_{y} f_{\gamma^1_k} \left( x_{k} - \rho \nabla_{x} f_{\gamma^2_k} \left(x_{k}, y_{k} \right), y_{k} + \rho \nabla_{y} f_{\gamma^2_k} \left(x_{k}, y_{k} \right) \right) \end{array}\right]
\end{equation}
with $ z_0 := z = (x,y) \in \mathbb{R}^d \times \mathbb{R}^d $. From the definition the one-step difference $ \bar{\Delta}=z_1-z $, then we have

\begin{enumerate}
\item $ \E \bar{\Delta}_{i}= - F_i\left( z \right) \eta + \mathcal{O}\left( \eta^2\right)  \quad \forall i = 1, \ldots,2d$;
\item $ \E \bar{\Delta}_{i} \bar{\Delta}_{j}= F_i\left( z \right) F_j\left( z \right) \eta^2 + \Sigma_{(i j)}\left( z \right) \eta^2 + \mathcal{O}\left( \eta^3\right)  \quad \forall i,j = 1, \ldots,2d$;
\item $\E \prod_{j=1}^s \Bar{\Delta}_{i_j} =\mathcal{O}\left(\eta^3\right) \quad \forall s \geq 3, \quad i_j \in \{ 1, \ldots, 2d\}.$
\end{enumerate}
All the functions above are evaluated at $ z $.
\end{lemma}
\end{mybox}

\begin{proof}[Proof of Lemma~\ref{mm:lemma:SEG_SDE_small_rho}]

First of all, we have that by definition and using a Taylor expansion,
\begin{align}
    x_{k+1} & = x_k - \eta \nabla_{x} f_{\gamma^1_k} \left( x_{k} - \rho \nabla_{x} f_{\gamma^2_k} \left(x_{k}, y_{k} \right), y_{k} + \rho \nabla_{y} f_{\gamma^2_k} \left(x_{k}, y_{k} \right) \right) \\
    & = x_k - \eta \nabla_{x} f_{\gamma^1_k} \left( x_{k}, y_{k} \right) + \eta \rho \nabla^2_{xx} f_{\gamma^1_k} \left( x_{k}, y_{k} \right) \nabla_{x} f_{\gamma^2_k} \left(x_{k}, y_{k} \right) \nonumber \\
 & - \eta \rho \nabla^2_{xy} f_{\gamma^1_k} \left( x_{k}, y_{k} \right) \nabla_{y} f_{\gamma^2_k} \left(x_{k}, y_{k} \right) + \mathcal{O}\left(\eta \rho^2 \right) \nonumber ,
\end{align}
and
\begin{align}
    y_{k+1} & = y_k + \eta \nabla_{y} f_{\gamma^1_k} \left( x_{k} -  \rho \nabla_{x} f_{\gamma^2_k} \left(x_{k}, y_{k} \right), y_{k} + \rho \nabla_{y} f_{\gamma^2_k} \left(x_{k}, y_{k} \right) \right) \\
    & = y_k + \eta \nabla_{y} f_{\gamma^1_k} \left( x_{k}, y_{k} \right) - \eta \rho \nabla^2_{xy} f_{\gamma^2_k} \left( x_{k}, y_{k} \right) \nabla_{x} f_{\gamma^2_k} \left(x_{k}, y_{k} \right) \nonumber \\
 & + \eta \rho \nabla^2_{yy} f_{\gamma_k} \left( x_{k}, y_{k} \right) \nabla_{y} f_{\gamma_k} \left(x_{k}, y_{k} \right) + \mathcal{O}\left(\eta \rho^2 \right) \nonumber .
\end{align}
Therefore
\begin{align}
    z_{1} & = z - \eta F_{\gamma^1}(z) + \mathcal{O}\left(\eta^2 \right),
\end{align}
which implies that
\begin{align}
    \E \left[z_{k+1}-z_{k} \right] & = -\eta F(z_k) + \mathcal{O}\left(\eta^2 \right),
\end{align}
which in turn implies that
\begin{equation}
     \E \bar{\Delta}_{i}=-F_i\left( z \right) \eta + \mathcal{O}\left( \eta^2\right)  \quad \forall i = 1, \ldots,2d.
\end{equation}
Second, we have that
\begin{align}
    \E \left[ \left(z_1- z\right)\left(z_1- z\right)^\top \right] & = \eta^2 \left[ \left(F(z) \right)\left(F(z) \right)^{\top} \right] + \eta^2\Sigma(z) + \mathcal{O}\left( \eta^3\right),
\end{align}
which implies that
\begin{equation}
    \E \bar{\Delta}_{i} \bar{\Delta}_{j}= F_i\left( z \right) F_j\left( z \right) \eta^2 + \Sigma_{(i j)}\left( z \right) \eta^2 + \mathcal{O}\left( \eta^3\right)  \quad \forall i,j = 1, \ldots,2d.
\end{equation}
Finally, by definition,
\begin{equation}
    \E \prod_{j=1}^s \Bar{\Delta}_{i_j} =\mathcal{O}\left(\eta^3\right) \quad \forall s \geq 3, \quad i_j \in \{ 1, \ldots, 2d\},
\end{equation}
which concludes our proof.
\end{proof}

\begin{proof}[Proof of Theorem~\ref{mm:thm:SEG_SDE_small_rho}] 
\label{mm:proof:SEG_SDE_small_rho}
To prove this result, all we need to do is check the conditions in Theorem~\ref{app:thm:milstein_moment_matching}. As we apply Lemma~\ref{app:lem:small_noise_sde_moments}, we make the following choices:

\begin{itemize}
\item $b(z)= - F(z)$;
\item $\sigma(z) =\Sigma(z)^{\frac{1}{2}}$.
\end{itemize}
First of all, we notice that $\forall i = 1, \ldots, 2d$, it holds that

\begin{itemize}
\item $\E \bar{\Delta}_{i} \overset{\text{1. Lemma~\ref{mm:lemma:SEG_SDE_small_rho}}}{=}- F_i\left( z \right)  \eta + \mathcal{O}\left( \eta^2\right )$;
\item $ \E \Delta_{i} \overset{\text{1. Lemma~\ref{app:lem:small_noise_sde_moments}}}{=} - F_i\left( z \right)  \eta + \mathcal{O}\left( \eta^2\right )$.
\end{itemize}
Therefore, we have that for some $K_1(z) \in G$,
\begin{equation}\label{mm:eq:SEG_cond1_small_rho}
\left|\E \Delta_{i}-\E \bar{\Delta}_{i}\right| \leq K_1(z) \eta^{2}, \quad \forall i = 1, \ldots,2d.
\end{equation}
Additionally, we notice that $\forall i,j = 1, \ldots, d$, it holds that

\begin{itemize}
\item $ \E \bar{\Delta}_{i} \bar{\Delta}_{j} \overset{\text{2. Lemma~\ref{mm:lemma:SEG_SDE_small_rho}}}{=} F_i\left( z \right) F_j\left( z \right) \eta^2 + \Sigma_{(i j)}\left( z \right) \eta^2 + \mathcal{O}\left( \eta^3\right) $;
\item $ \E \Delta_{i} \Delta_{j} \overset{\text{2. Lemma~\ref{app:lem:small_noise_sde_moments}}}{=}F_i\left( z \right) F_j\left( z \right) \eta^2 + \Sigma_{(i j)}\left( z \right) \eta^2 + \mathcal{O}\left( \eta^3\right) $.
\end{itemize}
Therefore, we have that for some $K_2(z) \in G$,
\begin{equation}\label{mm:eq:SEG_cond2_small_rho}
\left|\E \Delta_{i} \Delta_{j} - \E \bar{\Delta}_{i} \bar{\Delta}_{j}\right| \leq K_2(z) \eta^{2}, \quad \forall i,j = 1, \ldots, 2d.
\end{equation}
Additionally, we notice that $\forall s \geq 3, \forall i_j \in \{1, \ldots, 2d \}$, it holds that

\begin{itemize}
\item $ \E \prod_{j=1}^s \bar{\Delta}_{i_j}\overset{\text{3. Lemma~\ref{mm:lemma:SEG_SDE_small_rho}}}{=}\mathcal{O}\left(\eta^3\right)$;
\item $ \E \prod_{j=1}^s \Delta_{i_j}\overset{\text{3. Lemma~\ref{app:lem:small_noise_sde_moments}}}{=}\mathcal{O}\left(\eta^3\right)$.
\end{itemize}
Therefore, we have that for some $K_3(z) \in G$

\begin{equation}\label{mm:eq:SEG_cond3_small_rho}
\left|\E \prod_{j=1}^s \Delta_{i_j}-\E \prod_{j=1}^s \bar{\Delta}_{i_j}\right| \leq K_3(z) \eta^{2}.
\end{equation}
Additionally, for some $K_4(z) \in G$, $\forall i_j \in \{1, \ldots, d \}$

\begin{equation} \label{mm:eq:SEG_cond4_small_rho}
\E \prod_{j=1}^{ 3}\left|\bar{\Delta}_{\left(i_j\right)}\right| \overset{\text{3. Lemma~\ref{mm:lemma:SEG_SDE_small_rho}}}{\leq}K_4(z) \eta^{2}.
\end{equation}
Finally, Eq.~\ref{mm:eq:SEG_cond1_small_rho}, Eq.~\ref{mm:eq:SEG_cond2_small_rho}, Eq.~\ref{mm:eq:SEG_cond3_small_rho}, and Eq.~\ref{mm:eq:SEG_cond4_small_rho} allow us to conclude the proof.

\end{proof}

\subsection{Formal Derivation - SHGD} \label{mm:sec:formal_SHGD}
In this subsection, we present the first formal derivation of an SDE model for SHGD. We will consider the stochastic process $ Z_t \in \mathbb{R}^d $ defined as the solution of
\begin{equation}\label{mm:eq:SHGD_SDE}
d Z_t = - F^{\shgd} \left( Z_t \right) dt +\sqrt{\eta\Sigma^{\shgd}\left( Z_t \right)}d W_{t}.
\end{equation}
with
\begin{align}
    &F^{\shgd}(z):=\nabla \E \left[ \mathcal{H}_{\bgamma} \left( z \right)  \right],\\
    &\Sigma^{\shgd}(z):=\E \left[ \hat \xi_\bgamma(z)\hat \xi_\bgamma(z)^\top\right], \\
    & \hat \xi_\bgamma(z) = F^{\shgd}(z) - \nabla \mathcal{H}_{\bgamma} \left( z \right).
\end{align}
We remind the following equalities that will come in handy in the subsequent proofs:
\begin{align} \label{mm:eq:SHGD_sigma_star}
 \Sigma^{\shgd}(z)=\E \left[ \left( \nabla \E \left[ \mathcal{H}_{\gamma^1, \gamma^2} \left( z \right)  \right] - \nabla \mathcal{H}_{\gamma^1, \gamma^2} \left( z \right) \right) \left( \nabla  \E \left[ \mathcal{H}_{\gamma^1, \gamma^2} \left( z \right)  \right] - \nabla \mathcal{H}_{\gamma^1, \gamma^2} \left( z \right) \right)^{\top} \right],
\end{align}
\begin{equation}
     \E \left[ \mathcal{H}_{\gamma^1, \gamma^2} \left( z \right)  \right] = \E \left[ \frac{F_{\gamma^1}^{\top}\left( z \right)F_{\gamma^2}\left( z \right)}{2}\right],  \quad \text{and} \quad \E \left[ \nabla \mathcal{H}_{\gamma^1, \gamma^2} \left( z \right)  \right] = \E \left[ \frac{ F_{\gamma^1}^{\top}\left( z \right) \nabla F_{\gamma^2}\left( z \right) + F_{\gamma^2}^{\top}\left( z \right) \nabla F_{\gamma^1}\left( z \right)}{2}\right].
\end{equation}

\begin{mybox}{gray}
\begin{theorem}[Stochastic modified equations] \label{mm:thm:SHGD_SDE}
Let $0<\eta<1, T>0$ and set $N=\lfloor T / \eta\rfloor$. Let $ z_k \in \mathbb{R}^{2d}, 0 \leq k \leq N$ denote a sequence of SHGD iterations defined by Eq.~\ref{mm:eq:SHGD_Discr_Update}. Consider the stochastic process $Z_t$ defined in Eq.~\ref{mm:eq:SHGD_SDE} and fix some test function $g \in G$ and suppose that $g$ and its partial derivatives up to order 6 belong to $G$.

Then, under Assumption~\ref{app:ass:regularity_f}, there exists a constant $ C>0 $ independent of $ \eta $ such that for all $ k=0,1, \ldots, N $, we have

$$
\left|\E g\left(Z_{k \eta}\right)-\E g\left(z_k\right)\right| \leq C \eta .
$$

That is, the SDE \eqref{mm:eq:SHGD_SDE} is an order $ 1 $ weak approximation of the SHGD iterations \eqref{mm:eq:SHGD_Discr_Update}.
\end{theorem}
\end{mybox}

\begin{mybox}{gray}
\begin{lemma} \label{mm:lemma:SHGD_SDE}
Under the assumptions of Theorem~\ref{mm:thm:SHGD_SDE}, let $ 0<\eta<1 $ and consider $ z_k, k \geq 0 $ satisfying the SHGD iterations \eqref{mm:eq:SHGD_Discr_Update}
$$
z_{k+1}=z_k-\eta \nabla \mathcal{H}_{\gamma^1_k\gamma^2_k}\left(z_k \right)
$$
with $ z_0 := z = (x,y) \in \mathbb{R}^d \times \mathbb{R}^d $. From the definition the one-step difference $ \bar{\Delta}=z_1-z $, then we have

\begin{enumerate}
\item $ \E \bar{\Delta}_{i}=-\partial_{e_i} \E \left[ \mathcal{H}_{\gamma^1, \gamma^2}\right] \eta \quad \forall i = 1, \ldots,2d$;
\item $ \E \bar{\Delta}_{i} \bar{\Delta}_{j}=\partial_{e_i} \E \left[ \mathcal{H}_{\gamma^1, \gamma^2} \right] \partial_{e_j} \E \left[ \mathcal{H}_{\gamma^1, \gamma^2} \right] \eta^2 + \Sigma^{\shgd}_{(i j)} \eta^2 \quad \forall i,j = 1, \ldots,2d$;
\item $\E \prod_{j=1}^s \Bar{\Delta}_{i_j} =\mathcal{O}\left(\eta^3\right) \quad \forall s \geq 3, \quad i_j \in \{ 1, \ldots, 2d\}.$
\end{enumerate}
All the functions above are evaluated at $ z $.
\end{lemma}
\end{mybox}

\begin{proof}[Proof of Lemma~\ref{mm:lemma:SHGD_SDE}]

First of all, we have that by definition
\begin{equation}
    \E \left[ z_1- z \right] = - \eta \nabla \E \left[ \mathcal{H}_{\gamma^1, \gamma^2} \left( z \right) \right],
\end{equation}
which implies
\begin{equation}
    \E \bar{\Delta}_{i}=-\partial_{e_i} \E \left[ \mathcal{H}_{\gamma^1, \gamma^2} \left( z \right) \right] \eta \quad \forall i = 1, \ldots,2d.
\end{equation}

Second, we have that by definition
\begin{align}
    \E \left[ \left(z_1- z\right)\left(z_1- z\right)^\top \right] & = \eta^2 \left[   \nabla \E \left[ \mathcal{H}_{\gamma^1, \gamma^2} \left( z \right) \right]\nabla \E \left[ \mathcal{H}_{\gamma^1, \gamma^2} \left( z \right) \right]^\top \right] \nonumber  \\
    & + \eta^2\E \left[ \left( \nabla \E \left[ \mathcal{H}_{\gamma^1, \gamma^2} \left(z \right)  \right] - \nabla \mathcal{H}_{\gamma^1, \gamma^2} \left( z \right) \right) \left( \nabla\E \left[ \mathcal{H}_{\gamma^1, \gamma^2} \left( z \right)  \right] - \nabla\mathcal{H}_{\gamma^1, \gamma^2} \left( z \right) \right)^{\top} \right] \nonumber  \\
    & = \eta^2 \left[   \nabla \E \left[ \mathcal{H}_{\gamma^1, \gamma^2} \left( z \right) \right]\nabla \E \left[ \mathcal{H}_{\gamma^1, \gamma^2} \left( z \right) \right]^\top \right] + \eta^2\Sigma^{\shgd}(z),
\end{align}
which implies that
\begin{equation}
    \E \bar{\Delta}_{i} \bar{\Delta}_{j}=\partial_{e_i} \E \left[ \mathcal{H}_{\gamma^1, \gamma^2} \left( z \right) \right] \partial_{e_j} \E \left[ \mathcal{H}_{\gamma^1, \gamma^2} \left( z \right) \right] \eta^2 + \Sigma^{\shgd}_{(i j)}\left( z \right) \eta^2 \quad \forall i,j = 1, \ldots,2d.
\end{equation}
Finally, by definition

\begin{equation}
    \E \prod_{j=1}^s \Bar{\Delta}_{i_j} =\mathcal{O}\left(\eta^3\right) \quad \forall s \geq 3, \quad i_j \in \{ 1, \ldots, 2d\},
\end{equation}
which concludes our proof.
\end{proof}

\begin{proof}[Proof of Theorem~\ref{mm:thm:SHGD_SDE}] 
\label{mm:proof:SHGD_SDE}
To prove this result, all we need to do is check the conditions in Theorem~\ref{app:thm:milstein_moment_matching}. As we apply Lemma~\ref{app:lem:small_noise_sde_moments}, we make the following choices:

\begin{itemize}
\item $b(z)=- \nabla \E \left[ \mathcal{H}_{\gamma^1, \gamma^2} \left( z \right)  \right]$;
\item $\sigma(z) =\Sigma^{\shgd}(z)^{\frac{1}{2}}$.
\end{itemize}
First of all, we notice that $\forall i = 1, \ldots, 2d$, it holds that

\begin{itemize}
\item $\E \bar{\Delta}_{i} \overset{\text{1. Lemma~\ref{mm:lemma:SHGD_SDE}}}{=}-\partial_{e_i} \E \left[ \mathcal{H}_{\gamma^1, \gamma^2} \left( z \right)  \right]\eta$;
\item $ \E \Delta_{i} \overset{\text{1. Lemma~\ref{app:lem:small_noise_sde_moments}}}{=} -\partial_{e_i} \E \left[ \mathcal{H}_{\gamma^1, \gamma^2} \left( z \right)  \right]\eta +\mathcal{O}\left(\eta^2\right)$.
\end{itemize}
Therefore, we have that for some $K_1(z) \in G$,
\begin{equation}\label{mm:eq:SHGD_cond1}
\left|\E \Delta_{i}-\E \bar{\Delta}_{i}\right| \leq K_1(z) \eta^{2}, \quad \forall i = 1, \ldots,2d.
\end{equation}
Additionally, we notice that $\forall i,j = 1, \ldots, d$, it holds that
\begin{itemize}
\item $ \E \bar{\Delta}_{i} \bar{\Delta}_{j} \overset{\text{2. Lemma~\ref{mm:lemma:SHGD_SDE}}}{=}\partial_{e_i} \E \left[ \mathcal{H}_{\gamma^1, \gamma^2}\left( z \right) \right] \partial_{e_j} \E \left[ \mathcal{H}_{\gamma^1, \gamma^2}\left( z \right)  \right] \eta^2+ \Sigma^{\shgd}_{(i j)}\left( z \right) \eta^2$;
\item $ \E \Delta_{i} \Delta_{j} \overset{\text{2. Lemma~\ref{app:lem:small_noise_sde_moments}}}{=}\partial_{e_i} \E \left[ \mathcal{H}_{\gamma^1, \gamma^2}\left( z \right)  \right] \partial_{e_j} \E \left[ \mathcal{H}_{\gamma^1, \gamma^2}\left( z \right)  \right] \eta^2+ \Sigma^{\shgd}_{(i j)}\left( z \right) \eta^2 + \mathcal{O}\left(\eta^3 \right)$.
\end{itemize}
Therefore, we have that for some $K_2(z) \in G$,
\begin{equation}\label{mm:eq:SHGD_cond2}
\left|\E \Delta_{i} \Delta_{j} - \E \bar{\Delta}_{i} \bar{\Delta}_{j}\right| \leq K_2(z) \eta^{2}, \quad \forall i,j = 1, \ldots, 2d.
\end{equation}
Additionally, we notice that $\forall s \geq 3, \forall i_j \in \{1, \ldots, 2d \}$, it holds that
\begin{itemize}
\item $ \E \prod_{j=1}^s \bar{\Delta}_{i_j}\overset{\text{3. Lemma~\ref{mm:lemma:SHGD_SDE}}}{=}\mathcal{O}\left(\eta^3\right)$;
\item $ \E \prod_{j=1}^s \Delta_{i_j}\overset{\text{3. Lemma~\ref{app:lem:small_noise_sde_moments}}}{=}\mathcal{O}\left(\eta^3\right)$.
\end{itemize}
Therefore, we have that for some $K_3(z) \in G$,
\begin{equation}\label{mm:eq:SHGD_cond3}
\left|\E \prod_{j=1}^s \Delta_{i_j}-\E \prod_{j=1}^s \bar{\Delta}_{i_j}\right| \leq K_3(z) \eta^{2}.
\end{equation}
Additionally, for some $K_4(z) \in G$, $\forall i_j \in \{1, \ldots, d \}$,
\begin{equation} \label{mm:eq:SHGD_cond4}
\E \prod_{j=1}^{ 3}\left|\bar{\Delta}_{\left(i_j\right)}\right| \overset{\text{3. Lemma~\ref{mm:lemma:SHGD_SDE}}}{\leq}K_4(z) \eta^{2}.
\end{equation}
Finally, Eq.~\ref{mm:eq:SHGD_cond1}, Eq.~\ref{mm:eq:SHGD_cond2}, Eq.~\ref{mm:eq:SHGD_cond3}, and Eq.~\ref{mm:eq:SHGD_cond4} allow us to conclude the proof.

\end{proof}

\begin{mybox}{gray}
\begin{corollary}\label{mm:thm:SHGD_SDE_Simplified_SameSample}
Under the assumptions of Theorem~\ref{mm:thm:SHGD_SDE}. Additionally, let us assume that $\gamma^1=\gamma^2=\gamma$, the stochastic gradients are $\nabla_x f_{\gamma}(z) = \nabla_x f(z) + U^x$ and $\nabla_y f_{\gamma}(z) = \nabla_y f(z) + U^y$ such that $U^x$ and $U^y$ are independent noises that do not depend on $z$, whose expectation is $0$, and whose covariance matrix is $\Sigma$. Therefore, the SDE is:
\begin{equation}\label{mm:eq:SHGD_SDE_Simplified_SameSample}
d Z_t = - \nabla \mathcal{H} \left( Z_t \right) dt + \sqrt{\eta} \nabla^2 f \left( Z_t \right) \sqrt{\Sigma} d W_{t}.
\end{equation}
\end{corollary}
\end{mybox}

\begin{proof}[Proof of Corollary~\ref{mm:thm:SHGD_SDE_Simplified_SameSample}]

First of all, we notice that
\begin{align}
\E \left[ \mathcal{H}_{\gamma} \left( Z_t \right)  \right] & = \E \left[ \frac{\lVert \nabla_x f_{\gamma}\left( Z_t \right) \rVert_2^2 + \lVert \nabla_y f_{\gamma}\left( Z_t \right) \rVert_2^2}{2}\right] = \E \left[ \frac{\lVert \nabla_x f\left( Z_t \right) \rVert_2^2 + \lVert \nabla_y f\left( Z_t \right) \rVert_2^2}{2}\right] \nonumber  \\
& + \frac{\E \left[ (U^x)(U^x)^{\top}\right]+\E \left[ (U^y)(U^y)^{\top}\right]}{2}  = \mathcal{H} \left( Z_t \right) +  \frac{\E \left[ (U^x)(U^x)^{\top}\right]+\E \left[ (U^y)(U^y)^{\top}\right]}{2}.
\end{align}
Since $ \frac{\E \left[ (U^x)(U^x)^{\top}\right]+\E \left[ (U^y)(U^y)^{\top}\right]}{2}$ is independent on $z$, we ignore it as its gradient is $0$.

Second, based on our assumption of the noise structure, we can rewrite Eq.~\ref{mm:eq:SHGD_sigma_star} of the matrix $ \Sigma^{\shgd}\left( z \right)$ as
\begin{align}
\E \left[ \left( F^{\top}\left( z \right) \nabla F\left( z \right) - \frac{F_{\gamma^1}^{\top}\left( z \right) + F_{\gamma^2}^{\top}\left( z \right)}{2} \nabla F\left( z \right)\right) \left( F^{\top}\left( z \right) \nabla F\left( z \right) - \frac{F_{\gamma^1}^{\top}\left( z \right) + F_{\gamma^2}^{\top}\left( z \right)}{2} \nabla F\left( z \right)\right)^{\top} \right].
\end{align}
Since $\gamma^1 = \gamma^2 = \gamma$, and noticing that $F^{\top}\left( z \right) \nabla F\left( z \right) = \nabla^2 f\left( z \right) \nabla f\left( z \right)$, we have
\begin{equation}
    \Sigma^{\shgd}\left( z \right) = \nabla^2 f\left( z \right) \Sigma \nabla^2 f\left( z \right),
\end{equation}
which implies that
\begin{equation}
d Z_t = - \nabla \mathcal{H} \left( Z_t \right) dt + \sqrt{\eta} \nabla^2 f \left( Z_t \right) \sqrt{\Sigma} d W_{t}.
\end{equation}
\end{proof}

\begin{mybox}{gray}
\begin{corollary}\label{mm:thm:SHGD_SDE_Simplified_IndepSample}
Under the assumptions of Theorem~\ref{mm:thm:SHGD_SDE}. Additionally, let us assume that $\gamma^1$ and $\gamma^2$, are independent and the stochastic gradients can be written as $\nabla_x f_{\gamma^i}(z) = \nabla_x f(z) + U_x^i$ and $\nabla_y f_{\gamma^i}(z) = \nabla_y f(z) + U_y^i$ such that $U_x^i$ and $U_y^i$ are independent noises that do not depend on $z$. Therefore, the SDE is:
\begin{equation}\label{mm:eq:SHGD_SDE_Simplified_IndepSample}
d Z_t = - \nabla \mathcal{H} \left( Z_t \right) dt + \sqrt{\frac{\eta}{2}} \nabla^2 f \left( Z_t \right) \sqrt{\Sigma} d W_{t}.
\end{equation}
\end{corollary}
\end{mybox}

\begin{proof}[Proof of Corollary~\ref{mm:thm:SHGD_SDE_Simplified_IndepSample}]

First of all, we notice that
\begin{equation}
    \E \left[ \nabla \mathcal{H}_{\gamma^1, \gamma^2} \left( z \right)  \right] := \E \left[ \frac{ F_{\gamma^1}^{\top}\left( z \right) \nabla F_{\gamma^2}\left( z \right) + F_{\gamma^2}^{\top}\left( z \right) \nabla F_{\gamma^1}\left( z \right)}{2}\right] = F^{\top}\left( z \right) \nabla F\left( z \right) = \nabla \mathcal{H}\left( z \right).
\end{equation}
Second, based on our assumption of the noise structure, we can rewrite Eq.~\ref{mm:eq:SHGD_sigma_star} of the matrix $ \Sigma^{\shgd}\left( z \right)$ as
\begin{align}
\E \left[ \left( F^{\top}\left( z \right) \nabla F\left( z \right) - \frac{F_{\gamma^1}^{\top}\left( z \right) + F_{\gamma^2}^{\top}\left( z \right)}{2} \nabla F\left( z \right)\right) \left( F^{\top}\left( z \right) \nabla F\left( z \right) - \frac{F_{\gamma^1}^{\top}\left( z \right) + F_{\gamma^2}^{\top}\left( z \right)}{2} \nabla F\left( z \right)\right)^{\top} \right].
\end{align}
Since $\gamma^1$ and $\gamma^2$ are independent, and noticing that $F^{\top}\left( z \right) \nabla F\left( z \right) = \nabla^2 f\left( z \right) \nabla f\left( z \right)$, we have

\begin{equation}
    \Sigma^{\shgd}\left( z \right) = \frac{1}{2} \nabla^2 f\left( z \right) \Sigma \nabla^2 f\left( z \right),
\end{equation}
which implies that
\begin{equation}
d Z_t = - \nabla \mathcal{H} \left( Z_t \right) dt + \sqrt{\frac{\eta}{2}} \nabla^2 f \left( Z_t \right) \sqrt{\Sigma} d W_{t}.
\end{equation}
\end{proof}

\section{Bilinear Game - Insights}\label{mm:sec:PIBG_insights}
In this section, we study Bilinear Games of the form $f(x,y) = x^{\top} \mathbf{\Lambda} y$,  where $\mathbf{\Lambda}$ is a square, diagonal, and positive semidefinite matrix.
\subsection{SEG}
\begin{theorem}[Exact Dynamics of SEG] \label{mm:thm:SEG_Dynamic_PIBG}
Under the assumptions of Corollary~\ref{mm:thm:SEG_SDE_Simplified_SameSample}, for $f(x,y) = x^{\top} \mathbf{\Lambda} y$ and noise covariance matrices equal to $\sigma\mathbf{I}_d$, we have that
    \begin{equation}
    Z_t = \mathbf{\mathbf{\Tilde{E}}}(t) \mathbf{\mathbf{\Tilde{R}}}(t) \left( z + \sqrt{\eta} \sigma \int_{0}^t \mathbf{\mathbf{\Tilde{E}}}(-s) \mathbf{\mathbf{\Tilde{R}}}(-s)  \mathbf{M} d W_s\right),
\end{equation}
    with $\mathbf{\mathbf{\Tilde{E}}}(t)= \left[\begin{array}{ll} \mathbf{E}(t) & \mathbf{0}_d  \\  \mathbf{0}_d  & \mathbf{E}(t) \end{array}\right],\mathbf{\mathbf{\Tilde{R}}}(t)=\left[\begin{array}{ll} \mathbf{C}(t) & -\mathbf{S}(t)  \\  \mathbf{S}(t)  & \mathbf{C}(t) \end{array}\right]$, and $\mathbf{M}=\left[\begin{array}{ll} \mathbf{I}_d & - \rho \mathbf{\Lambda}  \\ \rho \mathbf{\Lambda}  & \mathbf{I}_d \end{array}\right] $,
where
\begin{equation}
    \mathbf{E}(t):= \diag{\left( e^{-\rho \lambda_{1}^{2} t}, \cdots, e^{-\rho \lambda_{d}^{2} t} \right)},
\end{equation}
\begin{equation}
    \mathbf{C}(t):= \diag{\left( \cos{(\lambda_1 t)}, \cdots, \cos{(\lambda_d t)}\right)},
\end{equation}
and
\begin{equation}
    \mathbf{S}(t):= \diag{\left( \sin{(\lambda_1 t)}, \cdots, \sin{(\lambda_d t)}\right)}.
\end{equation}
In particular, we have that

\begin{enumerate}
    \item $\E \left[ Z_t\right] = \mathbf{\mathbf{\Tilde{E}}}(t) \mathbf{\mathbf{\Tilde{R}}}(t) z \overset{t \rightarrow \infty}{=} 0$;
    \item The covariance matrix of is equal to \begin{equation}
    \eta \sigma^2 \left[\begin{array}{ll} \mathbf{I}_d - \mathbf{E}(2t) & \mathbf{0}_d  \\  \mathbf{0}_d  &  \mathbf{I}_d - \mathbf{E}(2t) \end{array}\right] \bar{\Sigma} \overset{t \rightarrow \infty}{=} \eta \sigma^2 \bar{\Sigma},
\end{equation}
where
\begin{equation}
    \bar{\Sigma} := \left[\begin{array}{ll} \mathbf{B}&  \mathbf{0}_d  \\  \mathbf{0}_d   & \mathbf{B}  \end{array}\right],
\end{equation}
and $\mathbf{B}:= \diag{\left( \frac{1 + \rho^2 \lambda_1^2}{2 \rho \lambda_1^2}, \cdots, \frac{1 + \rho^2 \lambda_d^2}{2 \rho \lambda_d^2} \right)}$;
\item If $\rho=0$, SGDA would indeed diverge.
\end{enumerate}
\end{theorem}

\begin{proof}
The SDEs of SEG are:
\begin{align}
    d X_t = - \mathbf{\Lambda} Y_t dt - \rho\mathbf{\Lambda} ^2 X_t dt + \sqrt{\eta}\mathbf{I}_d \sigma d W^x_t - \sqrt{\eta} \sigma \rho\mathbf{\Lambda}  d W^y_t
\end{align}
and
\begin{align}
    d Y_t = +\mathbf{\Lambda} X_t dt - \rho\mathbf{\Lambda}^2 Yt dt + \sqrt{\eta} \sigma\mathbf{I}_d W^y_t + \sqrt{\eta} \sigma \rho\mathbf{\Lambda} d W^x_t,
\end{align}
which can be rewritten as
\begin{align}
    d Z_t = \mathbf{A} Z_t dt + \sqrt{\eta} \sigma \mathbf{B} d W_t,
\end{align}
where
\begin{equation}
     \mathbf{A} = \left[\begin{array}{ll} - \rho\mathbf{\Lambda}^2 & -\mathbf{\Lambda} \\ \mathbf{\Lambda}  & - \rho\mathbf{\Lambda}^2  \end{array}\right] \quad \text{ and } \quad \mathbf{B} = \left[\begin{array}{ll}\mathbf{I}_d & - \rho\mathbf{\Lambda}  \\ \rho\mathbf{\Lambda}  &\mathbf{I}_d  \end{array}\right].
\end{equation}
Therefore, the solution is
\begin{equation}
    Z_t = e^{\mathbf{A} t} \left( z + \sqrt{\eta} \sigma \int_{0}^{t} e^{-\mathbf{A} s} \mathbf{B} d W_s \right).
\end{equation}
We observe that $\mathbf{A} = \mathbf{A}_1 + \mathbf{A}_2$ s.t.
\begin{equation}
    \mathbf{A}_1= \left[\begin{array}{ll} - \rho\mathbf{\Lambda}^2 & \mathbf{0}_d  \\  \mathbf{0}_d  & - \rho\mathbf{\Lambda}^2  \end{array}\right] \quad \text{ and } \quad \mathbf{A}_2= \left[\begin{array}{ll} \mathbf{0}_d & -\mathbf{\Lambda} \\ \mathbf{\Lambda}  & \mathbf{0}_d \end{array}\right],
\end{equation}
and that since these two matrix commute, $e^{\mathbf{A}t} = e^{\mathbf{A}_1 t} e^{\mathbf{A}_2 t}$. Clearly, we have that
\begin{equation}
    \mathbf{\mathbf{\Tilde{E}}}(t):=e^{\mathbf{A}_1 t} = \diag{\left( e^{-\rho \lambda_{1}^{2} t}, \cdots, e^{-\rho \lambda_{d}^{2} t}, e^{-\rho \lambda_{1}^{2} t}, \cdots, e^{-\rho \lambda_{d}^{2} t}  \right)} = \left[\begin{array}{ll} \mathbf{E}(t) & \mathbf{0}_d  \\  \mathbf{0}_d  & \mathbf{E}(t) \end{array}\right],
\end{equation}
where $\mathbf{E}(t):= \diag{\left( e^{-\rho \lambda_{1}^{2} t}, \cdots, e^{-\rho \lambda_{d}^{2} t} \right)}$.

Regarding $\mathbf{A}_2$, we observe that

\begin{equation}
    (\mathbf{A}_2 t)^{2k} = \diag{\left( (\lambda_1 t)^{2k} (-1)^{k}, \cdots, (\lambda_d t)^{2k} (-1)^{k}, (\lambda_1 t)^{2k} (-1)^{k}, \cdots, (\lambda_d t)^{2k} (-1)^{k} \right)}
\end{equation}
and that
\begin{equation}
    (\mathbf{A}_2 t)^{2k+1} = \left[\begin{array}{ll} \mathbf{0_d} & \mathbf{P}  \\  \mathbf{Q}  & \mathbf{0_d}  \end{array}\right] ,
\end{equation}
where
\begin{equation}
    \mathbf{P}:= \diag{\left( (\lambda_1 t)^{2k+1} (-1)^{k+1}, \cdots, (\lambda_d t)^{2k+1} (-1)^{k+1} \right)}
\end{equation}
and
\begin{equation}
    \mathbf{Q}:= \diag{\left( (\lambda_1 t)^{2k+1} (-1)^{k}, \cdots, (\lambda_d t)^{2k+1} (-1)^{k} \right)}.
\end{equation}
Therefore,
\begin{align}
    \mathbf{\mathbf{\Tilde{R}}}(t):= e^{\mathbf{A}_2 t} & = \sum_{k=0}^{\infty} \frac{(\mathbf{A}_2 t)^{2k}}{(2k)!} + \sum_{k=0}^{\infty} \frac{(\mathbf{A}_2 t)^{2k+1}}{(2k+1)!}  \nonumber \\ 
    & = \left[\begin{array}{ll} \mathbf{C}(t) & \mathbf{0}_d  \\  \mathbf{0}_d  & \mathbf{C}(t) \end{array}\right] + \left[\begin{array}{ll} \mathbf{0}_d & -\mathbf{S}(t)  \\  \mathbf{S}(t)  & \mathbf{0}_d \end{array}\right] = \left[\begin{array}{ll} \mathbf{C}(t) & -\mathbf{S}(t)  \\  \mathbf{S}(t)  & \mathbf{C}(t) \end{array}\right],
\end{align}
where
\begin{equation}
    \mathbf{C}(t):= \diag{\left( \cos{(\lambda_1 t)}, \cdots, \cos{(\lambda_d t)}\right)}
\end{equation}
and
\begin{equation}
    \mathbf{S}(t):= \diag{\left( \sin{(\lambda_1 t)}, \cdots, \sin{(\lambda_d t)}\right)}.
\end{equation}
Automatically, we get that
\begin{equation}
    e^{-\mathbf{A}_1 s} = \left[\begin{array}{ll} \mathbf{E}(-s) & \mathbf{0}_d  \\  \mathbf{0}_d  & \mathbf{E}(-s) \end{array}\right]
\end{equation}
and
\begin{align}
    e^{-\mathbf{A}_2 s} = \left[\begin{array}{ll} \mathbf{C}(s) & \mathbf{S}(s)  \\  -\mathbf{S}(s)  & \mathbf{C}(s) \end{array}\right],
\end{align}
which imply that
\begin{align}
    Z_t & = \left[\begin{array}{ll} \mathbf{E}(t) & \mathbf{0}_d  \\  \mathbf{0}_d  & \mathbf{E}(t) \end{array}\right] \left[\begin{array}{ll} \mathbf{C}(t) & -\mathbf{S}(t)  \\  \mathbf{S}(t)  & \mathbf{C}(t) \end{array}\right] \bigg( z \nonumber \\
    &  + \sqrt{\eta} \sigma \int_{0}^t \left[\begin{array}{ll} \mathbf{E}(-s) & \mathbf{0}_d  \\  \mathbf{0}_d  & \mathbf{E}(-s) \end{array}\right] \left[\begin{array}{ll} \mathbf{C}(s) & \mathbf{S}(s)  \\  -\mathbf{S}(s)  & \mathbf{C}(s) \end{array}\right]  \left[\begin{array}{ll}\mathbf{I}_d & - \rho\mathbf{\Lambda}  \\ \rho\mathbf{\Lambda}  &\mathbf{I}_d  \end{array}\right] \left[\begin{array}{l} d W^x_s \\ d W^y_s  \end{array}\right] \bigg).
\end{align}
To conclude, we have that
    \begin{equation}
    Z_t = \mathbf{\mathbf{\Tilde{E}}}(t) \mathbf{\mathbf{\Tilde{R}}}(t) \left( z + \sqrt{\eta} \sigma \int_{0}^t \mathbf{\mathbf{\Tilde{E}}}(-s) \mathbf{\mathbf{\Tilde{R}}}(-s)  \mathbf{M} d W_s\right),
\end{equation}
where $\mathbf{M}=\left[\begin{array}{ll}\mathbf{I}_d & - \rho \mathbf{\Lambda}  \\ \rho \mathbf{\Lambda}  &\mathbf{I}_d  \end{array}\right] $.

We observe that since the expected value of the noise terms is $0$, we have that
\begin{equation}
    \E[Z_t] = \left[\begin{array}{ll} \mathbf{E}(t) & \mathbf{0}_d  \\  \mathbf{0}_d  & \mathbf{E}(t) \end{array}\right] \left[\begin{array}{ll} \mathbf{C}(t) & -\mathbf{S}(t)  \\  \mathbf{S}(t)  & \mathbf{C}(t) \end{array}\right] z.
\end{equation}
Therefore, the expectation of $Z_t$ converges to $0$ exponentially fast, while spiraling around the origin. We observe that larger values of $\rho$ encourage a faster convergence of $\E[Z_t]$ to $0$.

Let us now have a look at the covariance matrix of this process:

$Var (Z_t) = \eta \sigma^2 \left[\begin{array}{ll} \mathbf{E}(2t) & \mathbf{0}_d  \\  \mathbf{0}_d  & \mathbf{E}(2t) \end{array}\right] \mathbf{\mathbf{\Tilde{R}}}(t) Var(V_t)  \mathbf{\mathbf{\Tilde{R}}}(t)^{\top}$, where

\begin{align}
    V_t & := \int_{0}^t \left[\begin{array}{ll} \mathbf{E}(-s) & \mathbf{0}_d  \\  \mathbf{0}_d  & \mathbf{E}(-s) \end{array}\right] \left[\begin{array}{ll} \mathbf{C}(s) & \mathbf{S}(s)  \\  -\mathbf{S}(s)  & \mathbf{C}(s) \end{array}\right]  \left[\begin{array}{ll}\mathbf{I}_d & - \rho\mathbf{\Lambda}  \\ \rho\mathbf{\Lambda}  & \mathbf{I}_d  \end{array}\right] \left[\begin{array}{l} d W^x_s \\ d W^y_s  \end{array}\right]  \nonumber  \\
     & = \int_{0}^t \left[\begin{array}{ll} \mathbf{E}(-s) (\mathbf{C}(s)  + \rho\mathbf{\Lambda} \mathbf{S}(s) ) & \mathbf{E}(-s) (\mathbf{S}(s)  - \rho\mathbf{\Lambda} \mathbf{C}(s))   \\  \mathbf{E}(-s) (\rho\mathbf{\Lambda} \mathbf{C}(s)-\mathbf{S}(s) )  &  \mathbf{E}(-s) (\mathbf{C}(s)  + \rho\mathbf{\Lambda} \mathbf{S}(s) ) \end{array}\right]  \left[\begin{array}{l} d W^x_s \\ d W^y_s  \end{array}\right]  \nonumber \\
    & = \left[\begin{array}{l} \int_{0}^t  e^{\rho \lambda_1^2 s }  ( \cos{(\lambda_1 s)} + \rho \lambda \sin{(\lambda_1 s)} ) d W^{x_1}_s + \int_{0}^t  e^{\rho \lambda_1^2 s }  ( \sin{(\lambda_1 s)} - \rho \lambda_1 \cos{(\lambda_1 s)} ) d W^{y_1}_s \\ \vdots \\ \int_{0}^t  e^{\rho \lambda_d^2 s }  ( \cos{(\lambda_d s)} + \rho \lambda \sin{(\lambda_d s)} ) d W^{x_d}_s + \int_{0}^t  e^{\rho \lambda_d^2 s }  ( \sin{(\lambda_d s)} - \rho \lambda_d \cos{(\lambda_d s)} ) d W^{y_d}_s  \\ \int_{0}^t  e^{\rho \lambda_1^2 s }  (- \sin{(\lambda_1 s)} + \rho \lambda \cos{(\lambda_1 s)} ) d W^{x_1}_s + \int_{0}^t  e^{\rho \lambda_1^2 s }  (\cos{(\lambda_1 s)} + \rho \lambda_1 \sin{(\lambda_1 s)} ) d W^{y_1}_s \\ \vdots \\ \int_{0}^t  e^{\rho \lambda_d^2 s }  (- \sin{(\lambda_d s)} + \rho \lambda \cos{(\lambda_d s)} ) d W^{x_d}_s + \int_{0}^t  e^{\rho \lambda_d^2 s }  (\cos{(\lambda_d s)} + \rho \lambda_d \sin{(\lambda_d s)} ) d W^{y_d}_s \end{array}\right] \nonumber  \\
    &  =:  \left[\begin{array}{l} a^{x_1}_1(t) + a^{y_1}_2(t) \\ \vdots \\ a^{x_d}_1(t) + a^{y_d}_2(t) \\ a^{x_1}_3(t) + a^{y_1}_4(t) \\ \vdots \\ a^{x_d}_3(t) + a^{y_d}_4(t)  \end{array}\right].
\end{align}
Therefore,
\begin{equation}
    Var(V_t) = \left[\begin{array}{ll} \mathbf{V}^{1,2}(t)  &  \mathbf{C}^{1,2,3,4}(t) \\  \mathbf{C}^{1,2,3,4}(t)  & \mathbf{V}^{3,4}(t)  \end{array}\right],
\end{equation}
such that
\begin{equation}
    \mathbf{V}^{1,2}_{i,i}(t) = Var(a^{x_i}_1(t)) + Var(a^{y_i}_2(t)), \quad \forall i \in \{1, \cdots, d \},
\end{equation}
\begin{equation}
    \mathbf{V}^{3,4}_{i,i}(t) = Var(a^{x_i}_3(t)) + Var(a^{y_i}_4(t)), \quad \forall i \in \{1, \cdots, d \},
\end{equation}
and
\begin{equation}
    \mathbf{C}^{1,2,3,4}_{i,i}(t) = Cov(a^{x_i}_1(t),a^{x_i}_3(t)) + Cov(a^{y_i}_1(t),a^{y_i}_3(t)), \quad \forall i \in \{1, \cdots, d \}.
\end{equation}
Using the well-know Itô's Isometry:
$$\E\left[\left(\int_0^t H_s d W_s\right)^2\right]=\E\left[\int_0^t H_s^2 d s\right],$$
we get that
\begin{align}
    & Var(a^{x_i}_1(t)) + Var(a^{y_i}_2(t)) =  \int_{0}^t  e^{2 \rho \lambda_i^2 s }  ( \cos{(\lambda_i s)} + \rho \lambda_i \sin{(\lambda_i s)} )^2 d s  \nonumber \\
 &+ \int_{0}^t  e^{2\rho \lambda_i^2 s }  ( \sin{(\lambda_i s)} - \rho \lambda_i \cos{(\lambda_i s)} )^2 d s \nonumber  \\
    & =  \int_{0}^t  e^{2 \rho \lambda_i^2 s } \left[  ( \cos{(\lambda_i s)} + \rho \lambda_i \sin{(\lambda_i s)} )^2 + ( \sin{(\lambda_i s)} - \rho \lambda_i \cos{(\lambda_i s)} )^2 \right] d s \nonumber  \\
    & = \int_{0}^t  e^{2 \rho \lambda_i^2 s } \left[  1 + \rho^2 \lambda_i^2 \right] d s \nonumber  \\
    & = \frac{1 + \rho^2 \lambda_i^2}{2 \rho \lambda_i^2} \left( e^{2 \rho \lambda_i^2 t }  -1\right).
\end{align}
We observe that if $\rho = 0$, this quantity is equal to $t$.

Then, we do a similar calculation:
\begin{align}
    & Var(a^{x_i}_3(t)) + Var(a^{y_i}_4(t)) =  \int_{0}^t  e^{2 \rho \lambda_i^2 s }  (- \sin{(\lambda_i s)} + \rho \lambda_i \cos{(\lambda_i s)} )^2 d s \nonumber \\
 & + \int_{0}^t  e^{2\rho \lambda_i^2 s }  (\cos{(\lambda_i s)} + \rho \lambda_i \sin{(\lambda_i s)} )^2 d s \nonumber  \\
    & =  \int_{0}^t  e^{2 \rho \lambda_i^2 s } \left[ (- \sin{(\lambda_i s)} + \rho \lambda_i \cos{(\lambda_i s)} )^2 + (\cos{(\lambda_i s)} + \rho \lambda_i \sin{(\lambda_i s)} )^2 \right] d s \nonumber  \\
    & = \int_{0}^t  e^{2 \rho \lambda_i^2 s } \left[  1 + \rho^2 \lambda_i^2 \right] d s \nonumber  \\
    & = \frac{1 + \rho^2 \lambda_i^2}{2 \rho \lambda_i^2} \left( e^{2 \rho \lambda_i^2 t }  -1\right).
\end{align}
We observe that if $\rho = 0$, also this quantity is equal to $t$.

Remembering now that
$$\E\left[\left(\int_0^t X_s d W_s\right)\left(\int_0^t Y_s d W_s\right)\right]=\E\left[\int_0^t X_s Y_s d s\right],$$
we have that
\begin{align}
    Cov(a^{x_i}_1(t),a^{x_i}_3(t)) +Cov(a^{y_i}_2(t),a^{y_i}_4(t)) & =  \int_{0}^t  e^{2 \rho \lambda_i^2 s }  (\cos{(\lambda_i s)} + \rho \lambda_i \sin{(\lambda_i s)} )(- \sin{(\lambda_i s)} + \rho \lambda_i \cos{(\lambda_i s)} ) d s \nonumber  \\
    & + \int_{0}^t  e^{2\rho \lambda_i^2 s }  (\sin{(\lambda_i s)} - \rho \lambda_i \cos{(\lambda_i s)} )(\cos{(\lambda_i s)} + \rho \lambda_i \sin{(\lambda_i s)} ) d s = 0.
\end{align}

To conclude, the covariance matrix of $Z_t$ is
\begin{equation}
    Var(Z_t) = \eta \sigma^2 \left[\begin{array}{ll} \mathbf{I}_d - \mathbf{E}(2t) & \mathbf{0}_d  \\  \mathbf{0}_d  &  \mathbf{I}_d - \mathbf{E}(2t) \end{array}\right] \bar{\Sigma} \overset{t \rightarrow \infty}{=} \eta \sigma^2 \bar{\Sigma},
\end{equation}
where
\begin{equation}
    \bar{\Sigma} := \left[\begin{array}{ll} \mathbf{B}&  \mathbf{0}_d  \\  \mathbf{0}_d   & \mathbf{B}  \end{array}\right]
\end{equation}
and $\mathbf{B}:= \diag{\left( \frac{1 + \rho^2 \lambda_1^2}{2 \rho \lambda_1^2}, \cdots, \frac{1 + \rho^2 \lambda_d^2}{2 \rho \lambda_d^2} \right)}$.

Of course, if $\rho =0$ the covariance matrix is actually $\eta \sigma^2  t \mathbf{I}_d$, meaning that the variance of SGDA diverges.
\end{proof}

\begin{lemma}
    Let us define the variance $\mathbf{B}_{i,i}(\rho) = \frac{1 + \rho^2 \lambda_i^2}{2 \rho \lambda_i^2} $ and consider it as a function of $\rho$. The following hold:
    \begin{enumerate}
        \item $\lim_{\rho \rightarrow 0} \mathbf{B}_{i,i}(\rho) = \infty$;
        \item $\lim_{\rho \rightarrow \infty} \mathbf{B}_{i,i}(\rho) = \infty$;
        \item $\mathbf{B}_{i,i}(\rho)$ is convex in $\rho$;
        \item $\rho = \frac{1}{\lambda_i}$ realizes the minimum and $\mathbf{B}_{i,i}\left(\frac{1}{\lambda_i}\right) = \frac{1}{\lambda_i}$;
        \item The trace of $\bar{\Sigma}$ is minimized by $\rho = \sqrt{\frac{\sum \frac{1}{\lambda_i^2}}{d}}$.
    \end{enumerate}
\end{lemma}
\begin{proof}
    The first four points are obvious while we spell out the last one. We observe that the trace of $\mathbf{B}$ is convex as the sum of convex functions and its derivative w.r.t. $\rho$ is
    \begin{equation}
        \frac{d}{d \rho} \left(\sum_{i=1}^{d} \frac{1 + \rho^2 \lambda_i^2}{2 \rho \lambda_i^2} \right) = \sum_{i=1}^{d} \frac{1}{2} - \frac{1}{2 \rho^2 \lambda_i^2},
    \end{equation}
    which implies that the optimal $\rho$ is indeed  $\rho = \sqrt{\frac{\sum \frac{1}{\lambda_i^2}}{d}}$.
\end{proof}

\paragraph{Insights - The trade-off in selecting $\rho$.} The curvature of the landscape influences the speed of convergence. Indeed, larger values of $\lambda_i$, which correspond to stronger interaction, speed up the exponential decay in the expected value of the iterates. Additionally, $\rho$ impacts the convergence speed in expectation as larger values boost such a decay. However, the peculiar way in which the noise and the landscape interact implies that larger values of $\rho$ might actually result in larger asymptotic variance. One observes that both $\rho \rightarrow 0$ and $\rho \rightarrow \infty$ result in infinite asymptotic variance. On the bright side, $\rho_i=\frac{1}{\lambda_i}$ is the optimal choice to reduce the variance along the $i$-th dimension. Unfortunately, this could possibly be very small and thus slow down the convergence. Finally, if one can only select a single $\rho$ across all parameters, then one might want to minimize the trace of the covariance matrix using $\rho= \sqrt{\frac{\sum \frac{1}{\lambda_i^2}}{d}}$.

\subsection{SHGD}
\begin{theorem}[Exact Dynamics of SHGD] \label{mm:thm:SHGD_Dynamic_PIBG}
Under the assumptions of Corollary~\ref{mm:thm:SHGD_SDE_Simplified_SameSample}, for $f(x,y) = x^{\top} \mathbf{\Lambda} y$ and noise covariance matrices equal to $\sigma\mathbf{I}_d$, we have that
    \begin{equation}
    Z_t = \mathbf{\Tilde{E}}(t) \left( z + \sqrt{\eta} \sigma \int_{0}^t \mathbf{\Tilde{E}}(-s) \mathbf{M} d W_s\right),
\end{equation}
    $\mathbf{\Tilde{E}}(t)= \left[\begin{array}{ll} \mathbf{E}(t) & \mathbf{0}_d  \\  \mathbf{0}_d  & \mathbf{E}(t) \end{array}\right]$, $\mathbf{M}=\left[\begin{array}{ll} \mathbf{0}_d &  \mathbf{\Lambda}  \\ \mathbf{\Lambda}  & \mathbf{0}_d  \end{array}\right] $,
where
\begin{equation}
    \mathbf{E}(t):= \diag{\left( e^{-\lambda_{1}^{2} t}, \cdots, e^{-\lambda_{d}^{2} t} \right)}.
\end{equation}
In particular, we have that
\begin{enumerate}
    \item $\E \left[ Z_t\right] = \mathbf{\Tilde{E}}(t) z \overset{t \rightarrow \infty}{=} 0$;
    \item The covariance matrix of $Z_t$ is equal to \begin{equation}
    \eta \frac{\sigma^2 }{2}\left[\begin{array}{ll} \mathbf{I}_d - \mathbf{E}(2t) & \mathbf{0}_d  \\  \mathbf{0}_d  &  \mathbf{I}_d - \mathbf{E}(2t) \end{array}\right] \bar{\Sigma} \overset{t \rightarrow \infty}{=} \eta \sigma^2 \bar{\Sigma},
\end{equation}
where
\begin{equation}
    \bar{\Sigma} := \left[\begin{array}{ll} \mathbf{I}_d &  \mathbf{0}_d  \\  \mathbf{0}_d   & \mathbf{I}_d  \end{array}\right].
\end{equation}
\end{enumerate}
\end{theorem}

\begin{proof}

The SDEs of SHGD are:
\begin{align}
    d X_t = -\mathbf{\Lambda} ^2 X_t dt + \sqrt{\eta} \sigma\mathbf{\Lambda}  d W^y_t
\end{align}
and
\begin{align}
    d Y_t = -\mathbf{\Lambda}^2 Yt dt + \sqrt{\eta} \sigma\mathbf{\Lambda}  d W^x_t,
\end{align}
which can be rewritten as
\begin{align}
    d Z_t = \mathbf{A} Z_t dt + \sqrt{\eta} \sigma \mathbf{B} d W_t,
\end{align}
where
\begin{equation}
    \mathbf{A}= \left[\begin{array}{ll} -\mathbf{\Lambda}^2 & \mathbf{0}_d  \\  \mathbf{0}_d  &  -\mathbf{\Lambda}^2  \end{array}\right] \quad \text{ and } \quad \mathbf{B} = \left[\begin{array}{ll} \mathbf{0}_d &\mathbf{\Lambda}  \\\mathbf{\Lambda}  & \mathbf{0}_d  \end{array}\right].
\end{equation}
Therefore, the solution is
\begin{equation}
    Z_t = e^{\mathbf{A} t} \left( z + \sqrt{\eta} \sigma \int_{0}^{t} e^{-\mathbf{A} s} \mathbf{B} d W_s \right).
\end{equation}
Clearly, we have that
\begin{equation}
    \mathbf{\mathbf{\Tilde{E}}}(t):=e^{\mathbf{A} t} = \diag{\left( e^{-\lambda_{1}^{2} t}, \cdots, e^{- \lambda_{d}^{2} t}, e^{- \lambda_{1}^{2} t}, \cdots, e^{- \lambda_{d}^{2} t}  \right)} = \left[\begin{array}{ll} \mathbf{E}(t) & \mathbf{0}_d  \\  \mathbf{0}_d  & \mathbf{E}(t) \end{array}\right],
\end{equation}
where $\mathbf{E}(t):= \diag{\left( e^{- \lambda_{1}^{2} t}, \cdots, e^{- \lambda_{d}^{2} t} \right)}$. Automatically, we get that
\begin{equation}
    e^{-\mathbf{A}_1 s} = \left[\begin{array}{ll} \mathbf{E}(-s) & \mathbf{0}_d  \\  \mathbf{0}_d  & \mathbf{E}(-s) \end{array}\right],
\end{equation}
which implies that
\begin{equation}
    Z_t = \left[\begin{array}{ll} \mathbf{E}(t) & \mathbf{0}_d  \\  \mathbf{0}_d  & \mathbf{E}(t) \end{array}\right] \left( z + \sqrt{\eta} \sigma \int_{0}^t \left[\begin{array}{ll} \mathbf{E}(-s) & \mathbf{0}_d  \\  \mathbf{0}_d  & \mathbf{E}(-s) \end{array}\right]   \left[\begin{array}{ll} \mathbf{0}_d  & \mathbf{\Lambda}  \\ \mathbf{\Lambda}  & \mathbf{0}_d   \end{array}\right] \left[\begin{array}{l} d W^x_s \\ d W^y_s  \end{array}\right] \right).
\end{equation}
To conclude, we have that
    \begin{equation}
    Z_t = \mathbf{\mathbf{\Tilde{E}}}(t) \left( z + \sqrt{\eta} \sigma \int_{0}^t \mathbf{\mathbf{\Tilde{E}}}(-s)  \mathbf{M} d W_s\right),
\end{equation}
where $\mathbf{M}=\left[\begin{array}{ll} \mathbf{0}_d  & \mathbf{\Lambda}  \\ \mathbf{\Lambda}  & \mathbf{0}_d   \end{array}\right] $.
We observe that

\begin{equation}
    \E[Z_t] = \left[\begin{array}{ll} \mathbf{E}(t) & \mathbf{0}_d  \\  \mathbf{0}_d  & \mathbf{E}(t) \end{array}\right] z
\end{equation}
because the parts dependent on $dW$ are martingales. Therefore, $\E[Z_t]$ converges to $0$ exponentially fast.

Let us now have a look at the covariance matrix of this process:

$Var (Z_t) = \eta \sigma^2 \left[\begin{array}{ll} \mathbf{E}(2t) & \mathbf{0}_d  \\  \mathbf{0}_d  & \mathbf{E}(2t) \end{array}\right]  Var(V_t)$, where

\begin{align}
    V_t & := \int_{0}^t \left[\begin{array}{ll} \mathbf{E}(-s) & \mathbf{0}_d  \\  \mathbf{0}_d  & \mathbf{E}(-s) \end{array}\right] \left[\begin{array}{ll} \mathbf{0}_d  & \mathbf{\Lambda}  \\ \mathbf{\Lambda}  & \mathbf{0}_d   \end{array}\right] \left[\begin{array}{l} d W^x_s \\ d W^y_s  \end{array}\right]  \nonumber \\
    & = \left[\begin{array}{l}  \int_{0}^t \lambda_1 e^{ \lambda_1^2 s }  d W^{y_1}_s \\ \vdots \\  \int_{0}^t \lambda_d e^{ \lambda_d^2 s }  d W^{y_d}_s  \\ \int_{0}^t \lambda_1 e^{ \lambda_1^2 s }  d W^{x_1}_s \\ \vdots \\  \int_{0}^t \lambda_d e^{ \lambda_d^2 s }  d W^{x_d}_s \end{array}\right]   =:  \left[\begin{array}{l} a^{y_1}(t) \\ \vdots \\ a^{y_d}(t)\\ a^{x_1}(t) \\ \vdots \\ a^{x_d}(t)  \end{array}\right].
\end{align}
Therefore,
\begin{equation}
    Var(V_t) = \left[\begin{array}{ll} \mathbf{V}^{1,y}(t)  &  \mathbf{0}_d \\  \mathbf{0}_d  & \mathbf{V}^{1,x}(t)  \end{array}\right],
\end{equation}
such that
\begin{equation}
    \mathbf{V}^{1,y}_{i,i}(t) = Var(a^{y_i}(t)), \quad \forall i \in \{1, \cdots, d \},
\end{equation}
and
\begin{equation}
    \mathbf{V}^{1,x}_{i,i}(t) = Var(a^{x_i}(t)), \quad \forall i \in \{1, \cdots, d \}.
\end{equation}
Using the well-known Itô's Isometry
$$\E\left[\left(\int_0^t H_s d W_s\right)^2\right]=\E\left[\int_0^t H_s^2 d s\right],$$
we get that
\begin{align}
    &  Var(a^{y_i}(t)) =  \int_{0}^t  e^{2 \lambda_i^2 s } \lambda_i^2 d s = \frac{1}{2} \left( e^{2 \lambda_i^2 t }  -1\right).
\end{align}
Similarly, we get that
\begin{align}
    &  Var(a^{x_i}(t)) =  \int_{0}^t  e^{2 \lambda_i^2 s } \lambda_i^2 d s = \frac{1}{2} \left( e^{2 \lambda_i^2 t }  -1\right).
\end{align}
Therefore, we conclude that the covariance matrix of $Z_t$ is
\begin{equation}
    Var(Z_t) = \eta \sigma^2 \left[\begin{array}{ll} \mathbf{I}_d - \mathbf{E}(2t) & \mathbf{0}_d  \\  \mathbf{0}_d  &  \mathbf{I}_d - \mathbf{E}(2t) \end{array}\right] \bar{\Sigma} \overset{t \rightarrow \infty}{=} \frac{\eta \sigma^2}{2} \bar{\Sigma},
\end{equation}
where
\begin{equation}
    \bar{\Sigma} := \left[\begin{array}{ll} \mathbf{I}_d&  \mathbf{0}_d  \\  \mathbf{0}_d   & \mathbf{I}_d  \end{array}\right].
\end{equation}
\end{proof}

\paragraph{Insights.} Just like for SEG, the curvature influences the speed of convergence of the algorithm. On the other, the asymptotic variance is independent of the curvature.

\paragraph{SEG vs SHGD.} We notice that if $\rho=1$, the exponential decay of SEG and SHGD is the same. However, in such a case, the asymptotic variance of SEG along the $i$-th dimension is $\eta \sigma^2\left(\frac{1}{2} +\frac{1}{2 \lambda_i}  \right)$ which is larger than that of SHGD which attains $\frac{\eta \sigma^2}{2}$. Differently, one can select $\rho_i^{\text{V}}=\frac{1}{\lambda_i}$, which realizes the minimum variance of SEG along the $i$-th dimension. Thus, the resulting variance is $\frac{\eta \sigma^2}{2 \lambda_i}$ which is smaller than $\frac{\eta \sigma^2}{2}$ if and only if $\lambda_i>1$. In such a case, SEG can be more optimal than SHGD, but since $\rho_i = \frac{1}{\lambda_i}<1$, it will converge more slowly than SHGD.

Therefore, selecting the size of $\rho$ or $\rho_i$ leads to a trade-off between the speed of convergence and the asymptotic variance. To conclude, there is no clear winner between the two methods as their performance depends on the curvature of the landscape.

\section{Generalized Game - Insights }\label{mm:sec:FBG_insights}
In this section, we study Generalized Games of the form $f(x,y) = \frac{x^{\top}\mathbf{A}x}{2} + x^{\top} \mathbf{\Lambda} y - \frac{y^{\top}\mathbf{A}y}{2}$,  where $\mathbf{\Lambda}$ and $\mathbf{A}$ are square, diagonal and positive semidefinite matrices. We notice that if $\mathbf{A}=\mathbf{0}$, these are classic Bilinear Games.
\subsection{SEG}
\begin{theorem}[Exact Dynamics of SEG] \label{mm:thm:SEG_Dynamic_FBG}
Under the assumptions of Corollary~\ref{mm:thm:SEG_SDE_Simplified_SameSample}, for $f(x,y) = \frac{x^{\top}\mathbf{A}x}{2} + x^{\top} \mathbf{\Lambda} y - \frac{y^{\top}\mathbf{A}y}{2}$ and noise covariance matrices equal to $\sigma\mathbf{I}_d$, we have that
    \begin{equation}
    Z_t = \mathbf{\Tilde{E}}(t) \mathbf{\Tilde{R}}(t) \left( z + \sqrt{\eta} \sigma \int_{0}^t \mathbf{\Tilde{E}}(-s) \mathbf{\Tilde{R}}(-s) \mathbf{M}d W_s\right),
\end{equation}
    $\mathbf{\Tilde{E}}(t)= \left[\begin{array}{ll} \mathbf{E}(t) & \mathbf{0}_d  \\  \mathbf{0}_d  & \mathbf{E}(t) \end{array}\right],\mathbf{\Tilde{R}}(t)=\left[\begin{array}{ll} \mathbf{C}(t) & -\mathbf{S}(t)  \\  \mathbf{S}(t)  & \mathbf{C}(t) \end{array}\right]$, and $M=\left[\begin{array}{ll} \mathbf{I}_d - \rho\mathbf{A}& - \rho \mathbf{\Lambda}  \\ \rho \mathbf{\Lambda}  & \mathbf{I}_d - \rho\mathbf{A} \end{array}\right] $,
where
\begin{equation}
    \mathbf{E}(t):= \diag{\left( e^{\rho \left(a_{1}^{2} - \lambda_1^2\right)t - a_1 t}, \cdots, e^{\rho \left(a_{d}^{2} - \lambda_d^2\right)t - a_d t} \right)},
\end{equation}
\begin{equation}
    \mathbf{C}(t):= \diag{\left( \cos{(\hat{\lambda}_1 t)}, \cdots, \cos{(\hat{\lambda}_d t)}\right)},
\end{equation} 
\begin{equation}
    \mathbf{S}(t):= \diag{\left( \sin{(\hat{\lambda}_d t)}, \cdots, \sin{(\hat{\lambda}_d t)}\right)},
\end{equation}
and $\hat{\lambda}_i:= \lambda_i (1-2 \rho a_i)$. In particular, if $\rho \left(a_{i}^{2} - \lambda_1^2\right) - a_i <0$:

\begin{enumerate}
    \item $\E \left[ Z_t\right] = \mathbf{\Tilde{E}}(t) \mathbf{\Tilde{R}}(t) z \overset{t \rightarrow \infty}{=} 0$;
    \item The covariance matrix of $Z_t$ is equal to \begin{equation}
    \eta \sigma^2 \left[\begin{array}{ll} \mathbf{I}_d - \mathbf{E}(2t) & \mathbf{0}_d  \\  \mathbf{0}_d  &  \mathbf{I}_d - \mathbf{E}(2t) \end{array}\right] \bar{\Sigma} \overset{t \rightarrow \infty}{=} \eta \sigma^2 \bar{\Sigma},
\end{equation}
where
\begin{equation}
    \bar{\Sigma} := \left[\begin{array}{ll} \mathbf{B} &  \mathbf{0}_d  \\  \mathbf{0}_d   & \mathbf{B}  \end{array}\right],
\end{equation}
and $\mathbf{B}:= \diag{\left(  \frac{(1-\rho a_1)^2 + \rho^2 \lambda_1^2}{2(a_1 + \rho( \lambda_{1}^{2}-a_1^2))}, \cdots,  \frac{(1-\rho a_d)^2 + \rho^2 \lambda_d^2}{2(a_d + \rho( \lambda_{d}^{2}-a_d^2))} \right)}$;
\item If $\rho=0$, SGDA would indeed always converge.
\end{enumerate}
\end{theorem}

\begin{proof}

The SDE is
\begin{align}
    d Z_t = \mathbf{D} Z_t dt + \sqrt{\eta} \sigma \mathbf{B} d W_t,
\end{align}
where
\begin{equation}
     \mathbf{D} = \left[\begin{array}{ll} \rho(\mathbf{A}^2 -\mathbf{\Lambda}^2)-\mathbf{A} & -\Lambda(\mathbf{I}_d-2 \rho \mathbf{A})  \\ \mathbf{\Lambda}(\mathbf{I}_d-2 \rho \mathbf{A})  & \rho(\mathbf{A}^2 -\mathbf{\Lambda}^2)-\mathbf{A}  \end{array}\right] \quad \text{ and } \quad \mathbf{B} = \left[\begin{array}{ll} \mathbf{I}_d - \rho\mathbf{A}& - \rho\mathbf{\Lambda}  \\ \rho\mathbf{\Lambda}  & \mathbf{I}_d  - \rho\mathbf{A}\end{array}\right].
\end{equation}
Therefore, the solution is

\begin{equation}
    Z_t = e^{\mathbf{D} t} \left( z + \sqrt{\eta} \sigma \int_{0}^{t} e^{-\mathbf{D} s} \mathbf{B} d W_s \right).
\end{equation}
We observe that $\mathbf{D} = \mathbf{\mathbf{D}_1} + \mathbf{\mathbf{D}_2} $ s.t.

\begin{equation}
    \mathbf{D}_1= \left[\begin{array}{ll} \rho(\mathbf{A}^2 -\mathbf{\Lambda}^2)-\mathbf{A} & \mathbf{0}_d  \\  \mathbf{0}_d  & \rho(\mathbf{A}^2 -\mathbf{\Lambda}^2)-\mathbf{A}  \end{array}\right] \quad \text{ and } \quad \mathbf{\mathbf{D}_2} = \left[\begin{array}{ll} \mathbf{0}_d & -\Lambda(\mathbf{I}_d-2 \rho \mathbf{A})  \\ \mathbf{\Lambda}(\mathbf{I}_d-2 \rho \mathbf{A})  & \mathbf{0}_d \end{array}\right]
\end{equation}
and that since these two matrix commute, $e^{\mathbf{D}t} = e^{\mathbf{D}_1 t} e^{\mathbf{D}_2 t}$. Clearly, we have that
\begin{equation}
    \mathbf{\mathbf{\Tilde{E}}}(t):=e^{\mathbf{D}_1 t} = \left[\begin{array}{ll} \mathbf{E}(t) & \mathbf{0}_d  \\  \mathbf{0}_d  & \mathbf{E}(t) \end{array}\right],
\end{equation}
where $\mathbf{E}(t):= \diag{\left( e^{\rho(a_1^2- \lambda_{1}^{2})t-a_1 t}, \cdots, e^{\rho(a_d^2- \lambda_{1}^{2})t-a_d t} \right)}$.

Regarding $\mathbf{D}_2$, we observe that $(\mathbf{D}_2 t)^{2k}$ is equal to
\begin{equation}
    {\scriptstyle\diag{\left( (\lambda_1 (1-2 \rho a_1) t)^{2k} (-1)^{k}, \cdots, (\lambda_d (1-2 \rho a_d) t)^{2k} (-1)^{k}, (\lambda_1 (1-2 \rho a_1) t)^{2k} (-1)^{k}, \cdots, (\lambda_d (1-2 \rho a_d) t)^{2k} (-1)^{k} \right)}}
\end{equation}
and
\begin{equation}
    (\mathbf{D}_2 t)^{2k+1} = \left[\begin{array}{ll} \mathbf{0_d} & \mathbf{P}  \\  \mathbf{Q}  & \mathbf{0_d}  \end{array}\right],
\end{equation}
with
\begin{equation}
    \mathbf{P}:= \diag{\left( (\lambda_1 (1-2 \rho a_1) t)^{2k+1} (-1)^{k+1}, \cdots, (\lambda_d (1-2 \rho a_d) t)^{2k+1} (-1)^{k+1} \right)}
\end{equation}
and
\begin{equation}
    \mathbf{Q}:= \diag{\left( (\lambda_1 (1-2 \rho a_1) t)^{2k+1} (-1)^{k}, \cdots, (\lambda_d (1-2 \rho a_d) t)^{2k+1} (-1)^{k} \right)}.
\end{equation}
Therefore,
\begin{align}
   \mathbf{\mathbf{\Tilde{R}}}(t):= e^{\mathbf{D}_2 t} & = \sum_{k=0}^{\infty} \frac{(\mathbf{D}_2 t)^{2k}}{(2k)!} + \sum_{k=0}^{\infty} \frac{(\mathbf{D}_2 t)^{2k+1}}{(2k+1)!} \nonumber \\
    & = \left[\begin{array}{ll} \mathbf{C}(t) & \mathbf{0}_d  \\  \mathbf{0}_d  & \mathbf{C}(t) \end{array}\right] + \left[\begin{array}{ll} \mathbf{0}_d & -\mathbf{S}(t)  \\  \mathbf{S}(t)  & \mathbf{0}_d \end{array}\right] = \left[\begin{array}{ll} \mathbf{C}(t) & -\mathbf{S}(t)  \\  \mathbf{S}(t)  & \mathbf{C}(t) \end{array}\right],
\end{align}
where
\begin{equation}
    \mathbf{C}(t):= \diag{\left( \cos{(\lambda_1 (1-2 \rho a_1) t)}, \cdots, \cos{(\lambda_d (1-2 \rho a_d) t)}\right)},
\end{equation}
and
\begin{equation}
    \mathbf{S}(t):= \diag{\left( \sin{(\lambda_1 (1-2 \rho a_1) t)}, \cdots, \sin{(\lambda_d (1-2 \rho a_d) t)}\right)}.
\end{equation}
Automatically, we get that
\begin{equation}
    e^{-\mathbf{D}_1 s} = \left[\begin{array}{ll} \mathbf{E}(-s) & \mathbf{0}_d  \\  \mathbf{0}_d  & \mathbf{E}(-s) \end{array}\right]
\end{equation}
and
\begin{align}
    e^{-\mathbf{D}_2 s} = \left[\begin{array}{ll} \mathbf{C}(s) & \mathbf{S}(s)  \\  -\mathbf{S}(s)  & \mathbf{C}(s) \end{array}\right],
\end{align}
which implies that
\begin{align}
    Z_t & = \left[\begin{array}{ll} \mathbf{E}(t) & \mathbf{0}_d  \\  \mathbf{0}_d  & \mathbf{E}(t) \end{array}\right] \left[\begin{array}{ll} \mathbf{C}(t) & -\mathbf{S}(t)  \\  \mathbf{S}(t)  & \mathbf{C}(t) \end{array}\right] \bigg( z  \nonumber  \\
    & + \sqrt{\eta} \sigma \int_{0}^t \left[\begin{array}{ll} \mathbf{E}(-s) & \mathbf{0}_d  \\  \mathbf{0}_d  & \mathbf{E}(-s) \end{array}\right] \left[\begin{array}{ll} \mathbf{C}(s) & \mathbf{S}(s)  \\  -\mathbf{S}(s)  & \mathbf{C}(s) \end{array}\right]  \left[\begin{array}{ll} \mathbf{I}_d - \rho\mathbf{A}& - \rho\mathbf{\Lambda}  \\ \rho\mathbf{\Lambda}  & \mathbf{I}_d  - \rho\mathbf{A}\end{array}\right] \left[\begin{array}{l} d W^x_s \\ d W^y_s  \end{array}\right] \bigg).
\end{align}
We observe that since the expected value of the noise terms is $0$, we have
\begin{equation}
    \E[Z_t] = \left[\begin{array}{ll} \mathbf{E}(t) & \mathbf{0}_d  \\  \mathbf{0}_d  & \mathbf{E}(t) \end{array}\right] \left[\begin{array}{ll} \mathbf{C}(t) & -\mathbf{S}(t)  \\  \mathbf{S}(t)  & \mathbf{C}(t) \end{array}\right] z.
\end{equation}
Therefore, if $\rho(a_i^2- \lambda_{i}^{2})-a_i <0$, $\E[Z_t]$ converges to $0$ exponentially fast, while spiraling around the origin.

Let us now have a look at the variance of this process:

$Var (Z_t) = \eta \sigma^2 \left[\begin{array}{ll} \mathbf{E}(2t) & \mathbf{0}_d  \\  \mathbf{0}_d  & \mathbf{E}(2t) \end{array}\right] \mathbf{\mathbf{\Tilde{R}}}(t) Var(V_t)  \mathbf{\mathbf{\Tilde{R}}}(t)^{\top}$, where
\begin{align}
V_t
&:= \int_0^t
\begin{bmatrix}
\mathbf{E}(-s) & \mathbf{0}_d\\
\mathbf{0}_d & \mathbf{E}(-s)
\end{bmatrix}
\begin{bmatrix}
\mathbf{C}(s) & \mathbf{S}(s)\\
-\mathbf{S}(s) & \mathbf{C}(s)
\end{bmatrix}
\nonumber\\[-1mm]
&\qquad\times
\begin{bmatrix}
\mathbf{I}_d-\rho\mathbf{A} & -\rho\mathbf{\Lambda}\\
\rho\mathbf{\Lambda} & \mathbf{I}_d-\rho\mathbf{A}
\end{bmatrix}
\begin{bmatrix}dW_s^x\\dW_s^y\end{bmatrix}
\nonumber\\[1mm]
&= \int_0^t
\begin{bmatrix}
\mathbf{P}(s) & \mathbf{Q}(s)\\
-\mathbf{Q}(s) & \mathbf{P}(s)
\end{bmatrix}
\begin{bmatrix}dW_s^x\\dW_s^y\end{bmatrix}
\nonumber\\[1mm]
&=:
\begin{bmatrix}
a_1^{x_1}(t)+a_2^{y_1}(t)\\
\vdots\\
a_1^{x_d}(t)+a_2^{y_d}(t)\\
a_3^{x_1}(t)+a_4^{y_1}(t)\\
\vdots\\
a_3^{x_d}(t)+a_4^{y_d}(t)
\end{bmatrix},
\end{align}
where the diagonal blocks are
\begin{align*}
\mathbf{P}(s)
&:=\mathbf{E}(-s)\bigl(
\mathbf{C}(s)(\mathbf{I}_d-\rho\mathbf{A})
+\rho\mathbf{\Lambda}\mathbf{S}(s)\bigr),\\
\mathbf{Q}(s)
&:=\mathbf{E}(-s)\bigl(
\mathbf{S}(s)(\mathbf{I}_d-\rho\mathbf{A})
-\rho\mathbf{\Lambda}\mathbf{C}(s)\bigr).
\end{align*}
For each $i\in\{1,\ldots,d\}$, define
\begin{align*}
\hat\lambda_i&:=\lambda_i(1-2\rho a_i),\\
K_i(s)&:=e^{[a_i-\rho(a_i^2-\lambda_i^2)]s},\\
p_i(s)&:=(1-\rho a_i)\cos(\hat\lambda_i s)
+\rho\lambda_i\sin(\hat\lambda_i s),\\
q_i(s)&:=(1-\rho a_i)\sin(\hat\lambda_i s)
-\rho\lambda_i\cos(\hat\lambda_i s).
\end{align*}
The component integrals in $V_t$ are then exactly
\begin{align*}
a_1^{x_i}(t)&=\int_0^t K_i(s)p_i(s)\,dW_s^{x_i}, &
a_2^{y_i}(t)&=\int_0^t K_i(s)q_i(s)\,dW_s^{y_i},\\
a_3^{x_i}(t)&=-\int_0^t K_i(s)q_i(s)\,dW_s^{x_i}, &
a_4^{y_i}(t)&=\int_0^t K_i(s)p_i(s)\,dW_s^{y_i}.
\end{align*}
Therefore,
\begin{equation}
    Var(V_t) = \left[\begin{array}{ll} \mathbf{V}^{1,2}(t)  &  \mathbf{C}^{1,2,3,4}(t) \\  \mathbf{C}^{1,2,3,4}(t)  & \mathbf{V}^{3,4}(t)  \end{array}\right],
\end{equation}
such that
\begin{equation}
    \mathbf{V}^{1,2}_{i,i}(t) = Var(a^{x_i}_1(t)) + Var(a^{y_i}_2(t)), \quad \forall i \in \{1, \cdots, d \},
\end{equation}
\begin{equation}
    \mathbf{V}^{3,4}_{i,i}(t) = Var(a^{x_i}_3(t)) + Var(a^{y_i}_4(t)), \quad \forall i \in \{1, \cdots, d \},
\end{equation}
and
\begin{equation}
    \mathbf{C}^{1,2,3,4}_{i,i}(t) = Cov(a^{x_i}_1(t),a^{x_i}_3(t)) + Cov(a^{y_i}_1(t),a^{y_i}_3(t)), \quad \forall i \in \{1, \cdots, d \}.
\end{equation}
Using the well-known Itô's Isometry,
$$\E\left[\left(\int_0^t H_s d W_s\right)^2\right]=\E\left[\int_0^t H_s^2 d s\right],$$
we get that
\begin{align}
    Var(a^{x_i}_1(t)) + Var(a^{y_i}_2(t)) & =  \int_{0}^t  e^{2(a_i - \rho(a_i^2- \lambda_{i}^{2}))s}  ( \cos{(\hat{\lambda}_i s)}(1-\rho a_i) + \rho \lambda_i \sin{(\hat{\lambda}_i s)} )^2 d s \nonumber \\
    & + \int_{0}^t  e^{2(a_i  - \rho(a_i^2- \lambda_{i}^{2}))s}  ( \sin{(\hat{\lambda}_i s)}(1-\rho a_i) - \rho \lambda_i \cos{(\hat{\lambda}_i s)} )^2 d s \nonumber  \\
    & = \int_{0}^t  e^{2(a_i - \rho(a_i^2- \lambda_{i}^{2}))s} \left[  (1-\rho a_i)^2 + \rho^2 \lambda_i^2 \right] d s \nonumber  \\
    & = \frac{(1-\rho a_i)^2 + \rho^2 \lambda_i^2}{2(a_i + \rho( \lambda_{i}^{2}-a_i^2))} \left( e^{2(a_i  + \rho(\lambda_{i}^{2}-a_i^2))t} -1\right).
\end{align}
Then, we do a similar calculation and find that
\begin{align}
    & Var(a^{x_i}_3(t)) + Var(a^{y_i}_4(t)) =  \frac{(1-\rho a_i)^2 + \rho^2 \lambda_i^2}{2(a_i + \rho( \lambda_{i}^{2}-a_i^2))} \left( e^{2(a_i  + \rho(\lambda_{i}^{2}-a_i^2))t} -1\right).
\end{align}
Remembering now that
$$\E\left[\left(\int_0^t X_s d W_s\right)\left(\int_0^t Y_s d W_s\right)\right]=\E\left[\int_0^t X_s Y_s d s\right],$$
we have that
\begin{align}
    Cov(a^{x_i}_1(t),a^{x_i}_3(t)) +Cov(a^{y_i}_2(t),a^{y_i}_4(t)) & = \int_{0}^t  e^{2 \rho \lambda_i^2 s }  (\cos{(\lambda_i s)} + \rho \lambda_i \sin{(\lambda_i s)} )(- \sin{(\lambda_i s)} + \rho \lambda_i \cos{(\lambda_i s)} ) d s \nonumber  \\
    & + \int_{0}^t  e^{2\rho \lambda_i^2 s }  (\sin{(\lambda_i s)} - \rho \lambda_i \cos{(\lambda_i s)} )(\cos{(\lambda_i s)} + \rho \lambda_i \sin{(\lambda_i s)} ) d s = 0.
\end{align}
Therefore, we conclude that the covariance matrix of $Z_t$ is
\begin{equation}
    Var(Z_t) = \eta \sigma^2 \left[\begin{array}{ll} \mathbf{I}_d -  \mathbf{E}(2t) & \mathbf{0}_d  \\  \mathbf{0}_d  &  \mathbf{I}_d -  \mathbf{E}(2t) \end{array}\right] \bar{\Sigma} \overset{t \rightarrow \infty}{=} \eta \sigma^2 \bar{\Sigma},
\end{equation}
with
\begin{equation}
    \bar{\Sigma} := \left[\begin{array}{ll} \mathbf{B}  & \mathbf{0}_d \\  \mathbf{0}_d  & \mathbf{B}  \end{array}\right],
\end{equation}
where
\begin{equation}\label{mm:eq:varFBG_app}
    \mathbf{B}:= \diag{\left(  \frac{(1-\rho a_1)^2 + \rho^2 \lambda_1^2}{2(a_1 + \rho( \lambda_{1}^{2}-a_1^2))}, \cdots,  \frac{(1-\rho a_d)^2 + \rho^2 \lambda_d^2}{2(a_d + \rho( \lambda_{d}^{2}-a_d^2))} \right)}.
\end{equation}
Empirical validation of Eq.~\ref{mm:eq:varFBG_app} is provided on the right of Figure~\ref{mm:fig:VarianceAndNoM}.

\end{proof}

\begin{lemma}
Let us define the variance $\mathbf{B}_{i,i}(\rho) = \frac{(1-\rho a_i)^2 + \rho^2 \lambda_i^2}{2(a_i + \rho( \lambda_{i}^{2}-a_i^2))} $ and consider it as a function of $\rho$. The following hold:
\begin{enumerate}
    \item  $\rho_i \left(a_{i}^{2} - \lambda_i^2\right)<0$ is necessary to converge faster than SGDA;
    \item If $\lambda_i>a_i$ and $\lim_{\rho \rightarrow \infty} \mathbf{B}_{i,i}(\rho) = \infty$;
    \item If $\lambda_i<a_i$ and $\lim_{\rho \rightarrow -\infty} \mathbf{B}_{i,i}(\rho) = \infty$;
    \item $\lim_{\rho \rightarrow \frac{-a_i}{\lambda_{i}^{2}-a_i^2}} \mathbf{B}_{i,i}(\rho) = \infty$;
    \item $\rho = \frac{1}{\lambda_i+ a_i}$ realizes the minimum of $\mathbf{B}_{i,i}$ and $\mathbf{B}_{i,i}\left(\frac{1}{\lambda_i+a_i}\right) = \frac{\eta\sigma^2}{2}\frac{\lambda_i}{(a_i+\lambda_i)^2}$;
    \item The trace of $\mathbf{B}$ is strictly convex in $\rho$, meaning that there is a unique minimizer.
\end{enumerate}
\end{lemma}
\begin{proof}
    The claims follow by direct calculation.
\end{proof}

\paragraph{Insights - The trade-off in selecting $\rho$.} \label{mm:parag:roleofrho_1} The curvature of the landscape influences the speed of convergence. Indeed, larger values of $a_i$, which correspond to stronger convexity/concavity, speed up the exponential decay in the expected value of the iterates. Differently, the relative size of $\lambda_i$ and $a_i$ influences the convergence depending on the sign of $\rho$. First of all, if $\rho_i \left(a_{i}^{2} - \lambda_i^2\right)>0$, SEG is slower than SGDA at converging and $\rho_i \left(a_{i}^{2} - \lambda_i^2\right)<0$ is necessary to converge faster than SGDA. This means that \textbf{negative} $\rho_i$ might be convenient if $a_{i}>\lambda_i$. Therefore, if $\rho_i$ has the correct sign, a \textbf{larger} absolute value implies \textbf{faster convergence}. However, we also have that the asymptotic variance along the $i$-th coordinate $\mathbf{B}_{i,i}(\rho_i)$ \textbf{explodes} if $|\rho_i|$ is too \textbf{large} or if $ \rho_i \rightarrow \frac{-a_i}{\lambda_i^2-a_i^2}$. On the bright side, $B_{i,i}(\rho_i)$ is a convex function of $\rho_i$ whose minimum is realized at $\rho^{\text{V}}_i=\frac{1}{a_i + \lambda_i}$. However, if $\rho^{\text{V}}_i$ is \textbf{small}, it \textbf{slows down} the convergence. Finally, if one has to choose a single value of $\rho$, one has to carefully select it as it will (de)accelerate different coordinates based on its sign. Fortunately, the trace of $\mathbf{B}$ is a convex function of $\rho$, meaning that there is an optimal $\rho^{*}$ that minimizes it.

\subsection{SHGD}
\begin{theorem}[Exact Dynamics of SHGD] \label{mm:thm:SHGD_Dynamic_FBG}
Under the assumptions of Corollary~\ref{mm:thm:SHGD_SDE_Simplified_SameSample}, for $f(x,y) = \frac{x^{\top}\mathbf{A}x}{2} + x^{\top} \mathbf{\Lambda} y - \frac{y^{\top}\mathbf{A}y}{2}$ and noise covariance matrices equal to $\sigma\mathbf{I}_d$, we have that
    \begin{equation}
    Z_t = \mathbf{\Tilde{E}}(t) \left( z + \sqrt{\eta} \sigma \int_{0}^t \mathbf{\Tilde{E}}(-s)\mathbf{M}d W_s\right),
\end{equation}
with $\mathbf{\Tilde{E}}(t)= \left[\begin{array}{ll} \mathbf{E}(t) & \mathbf{0}_d  \\  \mathbf{0}_d  & \mathbf{E}(t) \end{array}\right]$, $M=\left[\begin{array}{ll}\mathbf{A}&  \mathbf{\Lambda}  \\ \mathbf{\Lambda}  & -\mathbf{A}  \end{array}\right] $,
where
\begin{equation}
    \mathbf{E}(t):= \diag{\left( e^{-\left(\lambda_{1}^{2}+a_{1}^{2}  \right)t}, \cdots, e^{-\left(\lambda_{d}^{2}+a_{d}^{2}  \right)t} \right)}.
\end{equation}
In particular, we have that
\begin{enumerate}
    \item $\E \left[ Z_t\right] = \mathbf{\Tilde{E}}(t) z \overset{t \rightarrow \infty}{=} 0$;
    \item The covariance matrix of $Z_t$ is equal to \begin{equation}
    \eta \frac{\sigma^2 }{2}\left[\begin{array}{ll} \mathbf{I}_d - \mathbf{E}(2t) & \mathbf{0}_d  \\  \mathbf{0}_d  &  \mathbf{I}_d - \mathbf{E}(2t) \end{array}\right] \bar{\Sigma} \overset{t \rightarrow \infty}{=} \eta \sigma^2 \bar{\Sigma},
\end{equation}
where
\begin{equation}
    \bar{\Sigma} := \left[\begin{array}{ll} \mathbf{I}_d &  \mathbf{0}_d  \\  \mathbf{0}_d   & \mathbf{I}_d  \end{array}\right].
\end{equation}
\end{enumerate}
\end{theorem}

\begin{proof}
The SDE is
\begin{align}
    d Z_t = \mathbf{D} Z_t dt + \sqrt{\eta} \sigma \mathbf{B} d W_t,
\end{align}
where
\begin{equation}
     \mathbf{D} = \left[\begin{array}{ll} - (\mathbf{\Lambda}^2 + \mathbf{A}^2) & \mathbf{0}_d  \\  \mathbf{0}_d  &  -(\mathbf{\Lambda}^2 + \mathbf{A}^2)  \end{array}\right] \quad \text{ and } \quad \mathbf{B} = \left[\begin{array}{ll}\mathbf{A}&\mathbf{\Lambda}  \\ \mathbf{\Lambda}  & -\mathbf{A}  \end{array}\right].
\end{equation}
Therefore, the solution is
\begin{equation}
    Z_t = e^{\mathbf{D} t} \left( z + \sqrt{\eta} \sigma \int_{0}^{t} e^{-\mathbf{D} s} \mathbf{B} d W_s \right).
\end{equation}
Clearly, we have that
\begin{equation}
    \mathbf{\mathbf{\Tilde{E}}}(t):=e^{\mathbf{D} t} = \diag{\left( e^{- (\lambda_{1}^{2}+a_{1}^{2}) t}, \cdots, e^{- (\lambda_{d}^{2}+a_{d}^{2}) t}, e^{- (\lambda_{1}^{2}+a_{1}^{2}) t}, \cdots, e^{- (\lambda_{d}^{2}+a_{d}^{2}) t}  \right)} = \left[\begin{array}{ll} \mathbf{E}(t) & \mathbf{0}_d  \\  \mathbf{0}_d  & \mathbf{E}(t) \end{array}\right],
\end{equation}
where $\mathbf{E}(t):= \diag{\left( e^{- (\lambda_{1}^{2}+a_{1}^{2}) t}, \cdots, e^{- (\lambda_{d}^{2}+a_{d}^{2}) t} \right)}$. Automatically, we get that
\begin{equation}
    e^{-\mathbf{D} s} = \left[\begin{array}{ll} \mathbf{E}(-s) & \mathbf{0}_d  \\  \mathbf{0}_d  & \mathbf{E}(-s) \end{array}\right],
\end{equation}
which implies that
\begin{equation}
    Z_t = \left[\begin{array}{ll} \mathbf{E}(t) & \mathbf{0}_d  \\  \mathbf{0}_d  & \mathbf{E}(t) \end{array}\right] \left( z + \sqrt{\eta} \sigma \int_{0}^t \left[\begin{array}{ll} \mathbf{E}(-s) & \mathbf{0}_d  \\  \mathbf{0}_d  & \mathbf{E}(-s) \end{array}\right]   \left[\begin{array}{ll}\mathbf{A}& \mathbf{\Lambda}  \\ \mathbf{\Lambda}  & -\mathbf{A}   \end{array}\right] \left[\begin{array}{l} d W^x_s \\ d W^y_s  \end{array}\right] \right).
\end{equation}
To conclude, we have that
    \begin{equation}
    Z_t = \mathbf{\mathbf{\Tilde{E}}}(t) \left( z + \sqrt{\eta} \sigma \int_{0}^t \mathbf{\mathbf{\Tilde{E}}}(-s)  \mathbf{M} d W_s\right),
\end{equation}
where $\mathbf{M}=\left[\begin{array}{ll}\mathbf{A} & \mathbf{\Lambda}  \\ \mathbf{\Lambda}  & -\mathbf{A}   \end{array}\right] $.

We observe that since the expected value of the noise is $0$,
\begin{equation}
    \E[Z_t] = \left[\begin{array}{ll} \mathbf{E}(t) & \mathbf{0}_d  \\  \mathbf{0}_d  & \mathbf{E}(t) \end{array}\right] z.
\end{equation}
Therefore, it converges to $0$ exponentially fast.

Let us now have a look at the covariance matrix of this process:

$Var (Z_t) = \eta \sigma^2 \left[\begin{array}{ll} \mathbf{E}(2t) & \mathbf{0}_d  \\  \mathbf{0}_d  & \mathbf{E}(2t) \end{array}\right]  Var(V_t)$, where,
\begin{align}
    V_t & := \int_{0}^t \left[\begin{array}{ll} \mathbf{E}(-s) & \mathbf{0}_d  \\  \mathbf{0}_d  & \mathbf{E}(-s) \end{array}\right] \left[\begin{array}{ll}\mathbf{A}& \mathbf{\Lambda}  \\ \mathbf{\Lambda}  & -\mathbf{A}   \end{array}\right] \left[\begin{array}{l} d W^x_s \\ d W^y_s  \end{array}\right]  \nonumber  \\
    & = \left[\begin{array}{l}  \int_{0}^t \lambda_1 e^{ (\lambda_{1}^{2}+a_{1}^{2}) s }  d W^{y_1}_s + \int_{0}^t a_1 e^{ (\lambda_{1}^{2}+a_{1}^{2}) s }  d W^{x_1}_s \\ \vdots \\ \int_{0}^t \lambda_d e^{ (\lambda_{d}^{2}+a_{d}^{2}) s }  d W^{y_d}_s + \int_{0}^t a_d e^{ (\lambda_{d}^{2}+a_{d}^{2}) s }  d W^{x_d}_s  \\ \int_{0}^t \lambda_1 e^{ (\lambda_{1}^{2}+a_{1}^{2}) s }  d W^{x_1}_s + \int_{0}^t a_1 e^{ (\lambda_{1}^{2}+a_{1}^{2}) s }  d W^{y_1}_s \\ \vdots \\ \int_{0}^t \lambda_d e^{ (\lambda_{d}^{2}+a_{d}^{2}) s }  d W^{x_d}_s + \int_{0}^t a_d e^{ (\lambda_{d}^{2}+a_{d}^{2}) s }  d W^{y_d}_s \end{array}\right]   =:  \left[\begin{array}{l} a_1^{x_1}(t) + a_2^{y_1}(t) \\ \vdots \\ a_1^{x_d}(t) + a_2^{y_d}(t)\\ a_3^{x_1}(t) + a_4^{y_1}(t) \\ \vdots \\ a_3^{x_d}(t) + a_4^{y_d}(t)  \end{array}\right].
\end{align}
Therefore,
\begin{equation}
    Var(V_t) = \left[\begin{array}{ll} \mathbf{V}^{1,2}(t)  &  \mathbf{0}_d \\  \mathbf{0}_d  & \mathbf{V}^{3,4}(t)  \end{array}\right],
\end{equation}
such that
\begin{equation}
    \mathbf{V}^{1,2}_{i,i}(t) = Var(a_1^{x_i}(t))+Var(a_2^{y_i}(t)), \quad \forall i \in \{1, \cdots, d \},
\end{equation}
and
\begin{equation}
    \mathbf{V}^{3,4}_{i,i}(t) = Var(a_3^{x_i}(t))+Var(a_4^{y_i}(t)), \quad \forall i \in \{1, \cdots, d \}.
\end{equation}
Using the well-known Itô's Isometry
$$\E\left[\left(\int_0^t H_s d W_s\right)^2\right]=\E\left[\int_0^t H_s^2 d s\right],$$
we get that
\begin{align}
    &  Var(a_1^{x_i}(t))+Var(a_2^{y_i}(t)) =  \int_{0}^t  e^{2 (\lambda_{i}^{2}+a_{i}^{2}) s } \lambda_i^2 d s + \int_{0}^t  e^{2 (\lambda_{i}^{2}+a_{i}^{2}) s } a_i^2 d s = \frac{1}{2} \left( e^{2 (\lambda_{i}^{2}+a_{i}^{2}) t }  -1 \right).
\end{align}
Similarly, we get that
\begin{align}
    &  Var(a_3^{x_i}(t))+Var(a_4^{y_i}(t)) =  \frac{1}{2} \left( e^{2 (\lambda_{i}^{2}+a_{i}^{2}) t }  -1 \right).
\end{align}
Therefore, we conclude that the covariance matrix of $Z_t$ is
\begin{equation}
    Var(Z_t) = \eta \sigma^2 \left[\begin{array}{ll} \mathbf{I}_d - \mathbf{E}(2t) & \mathbf{0}_d  \\  \mathbf{0}_d  &  \mathbf{I}_d - \mathbf{E}(2t) \end{array}\right] \bar{\Sigma} \overset{t \rightarrow \infty}{=} \frac{\eta \sigma^2}{2} \bar{\Sigma},
\end{equation}
where
\begin{equation}
    \bar{\Sigma} := \left[\begin{array}{ll} \mathbf{I}_d&  \mathbf{0}_d  \\  \mathbf{0}_d   & \mathbf{I}_d  \end{array}\right].
\end{equation}
\end{proof}

\paragraph{SEG vs SHGD.}  \label{mm:parag:roleofrho_2} Interestingly, for both algorithms, the curvature of the landscape influences the speed of convergence. However, the asymptotic covariance matrix of SHGD is not influenced by it. Much differently, the speed of convergence of the expected value of $Z_t$ is strongly influenced by the values of $a_i$, $\lambda_i$, and for SEG also by the sign and magnitude of $\rho$. For example, if $(\lambda_i^2-a_i^2)\rho^{H}_i > a_i^2 + \lambda_i^2 - a_i$, SEG exponentially decays \textbf{faster} than SHGD. However, this results in SEG having a \textbf{larger} asymptotic variance. Another interesting choice is to reduce the asymptotic variance of SEG by selecting $\rho^{V}_i = \frac{1}{\lambda_i + a_i}$. In this case, SEG attains its lowest asymptotic variance $\frac{\eta \sigma^2\lambda_i}{2(a_i + \lambda_i)^2}$, which is smaller than $\frac{\eta \sigma^2}{2}$ reached by SHGD only if $a_i^2+\lambda_i^2-\lambda_i>0$. Finally, if $a_i<0$, $Z=0$ is a \textit{bad saddle} that one wishes to escape. While SEG can escape it, SHGD is pulled towards it.

Therefore, selecting the size of $\rho$ or $\rho_i$ leads to a trade-off between the speed of convergence and the asymptotic variance. To conclude, there is no clear winner between the two methods as the entire dynamics depend on the curvature of the landscape.

\section{Convergence Guarantees}

In this section, we provide a complete and precise characterization of the dynamics of the Hamiltonian under the dynamics of SEG and SHGD. We then use the latter to derive convergence bounds and establish conditions under which stepsize schedulers guarantee asymptotic convergence. For simplicity, we write $\bigO(\text{Noise})$ for the terms that depend on $dW_t$ as they vanish once we take an expectation.

In this section, we will often make use of the following shorthand:

\begin{enumerate}
    \item $H_t = \E_\bgamma[\mathcal{H}_{\bgamma}(Z_t)] = \E_{\gamma^1, \gamma^2} \left[ \mathcal{H}_{\gamma^1, \gamma^2}(Z_t)\right]= \E_\bgamma \left[ \frac{F_{\gamma^1}^{\top}(Z_t)F_{\gamma^2}(Z_t)}{2} \right]$;
    \item $\Sigma^{\shgd}_t:= \Sigma^{\shgd}(Z_t)$ and $\Sigma^{\seg}_t:= \Sigma^{\seg}(Z_t)$;
    \item $F_t = F(Z_t)$, $\nabla F_t = \nabla F(Z_t)$,  $\nabla f_t = \nabla f(Z_t)$, and $\nabla^2 f_t = \nabla^2 f(Z_t)$.
\end{enumerate}

\subsection{SHGD}
\begin{lemma}[Dynamics of Hamiltonian] \label{mm:thm:SHGD_DynHamil}
Let $Z_t$ be the solution of the SDE of SHGD. Then,
$$\E\left[\dot H_t\right] = - \E\left[\|\nabla H_t\|^2\right] + \frac{\eta}{2} \tr\left(\E\left[\Sigma^{\shgd}_t\nabla^2 H_t\right]\right).$$
\end{lemma}

\begin{proof}
The SDE for SHGD is:

\begin{equation}
    d Z_t = - \nabla \E_{\bgamma} \left[ \mathcal{H}_{\bgamma} \left( Z_t \right)  \right] dt + \sqrt{\eta} \sqrt{\Sigma^{\shgd}_t}d W_{t}.
\end{equation}
Therefore, by Itô's Lemma we have
\begin{align}
     d\E_{\bgamma} \left[ \mathcal{H}_{\bgamma}(Z_t) \right] = &  - \lVert \nabla \E_{\bgamma} \left[ \mathcal{H}_{\bgamma}(Z_t) \right] \rVert_2^2  dt  + \frac{\eta}{2} \tr \left(  \sqrt{\Sigma^{\shgd}_t}  \nabla^2 \E_{\bgamma} \left[ \mathcal{H}_{\bgamma}(Z_t) \right]  \sqrt{\Sigma^{\shgd}_t}  \right)dt + \bigO(\text{Noise}).
\end{align}
Therefore,
\begin{align}
  d \E \left[ \E_{\bgamma} \left[ \mathcal{H}_{\bgamma}(Z_t) \right] \right]= &  - \E \left[\lVert \nabla \E_{\bgamma} \left[ \mathcal{H}_{\bgamma}(Z_t) \right] \rVert_2^2 \right] dt  + \frac{\eta}{2} \tr \left( \E \left[ \sqrt{\Sigma^{\shgd}_t}  \nabla^2 \E_{\bgamma} \left[ \mathcal{H}_{\bgamma}(Z_t) \right]  \sqrt{\Sigma^{\shgd}_t}  \right] \right)dt,
\end{align}
which implies that
\begin{equation}
    \E\left[\dot H_t\right] = - \E\left[\|\nabla H_t\|^2\right] + \frac{\eta}{2} \tr\left(\E\left[\Sigma^{\shgd}_t\nabla^2 H_t\right]\right).
\end{equation}
\end{proof}

\begin{theorem}[SHGD General Convergence] \label{mm:theorem:SHGD_GenConv}Consider the solution $Z_t$ of the SHGD SDE with $\gamma^1\ne\gamma^2$.
Let $v_t := \E \left[\E_{\bgamma}  \left[ \lVert \nabla \mathcal{H} \left( Z_t \right) -  \nabla \mathcal{H}_{\bgamma} \left( Z_t \right) \rVert_2^2 \right]\right]$ measure the error in $ \nabla \mathcal{H}$, in expectation over the whole randomness up to time $t$. Suppose that:
\begin{enumerate}
    \item The smallest eigenvalue (in absolute value) $\mu$ of $\nabla^2 f(z)$ is non-zero;
    \item $\tr \left(\nabla^2 H(z) \right) < \mathcal{L}_{\mathcal{T}}$, for all $z\in\R^{2d}$.
\end{enumerate}
Then,
\begin{equation}
    \E \left[ H_t \right] \leq  e^{-2\mu^2t} \left[ H_0 + \frac{\eta\mathcal{L}_{\mathcal{T}}}{2} \int_0^t v_s  e^{2\mu^2 s} ds \right].
\end{equation}
\end{theorem}

\begin{proof}
Under these assumptions,
\begin{align}
    d H_t = & - \lVert \nabla H_t \rVert^2 dt + \frac{\eta}{2} \tr \left( \nabla^2 H_t \Sigma^{\shgd}_t \right) dt + \bigO(\text{Noise})   \nonumber \\
    = & - \lVert F^{\top}_t \nabla F_t \rVert^2 dt + \frac{\eta}{2} \tr \left( \nabla^2 H_t \Sigma^{\shgd}_t \right) dt + \bigO(\text{Noise}) \nonumber  \\
    = & - \lVert \nabla^2 f_t \nabla f_t \rVert^2 dt + \frac{\eta}{2} \tr \left( \nabla^2 H_t \Sigma^{\shgd}_t \right) dt + \bigO(\text{Noise})  \nonumber  \\
    \leq & - \mu^2  \lVert  \nabla f_t \rVert^2 dt + \frac{\eta}{2} \tr \left( \nabla^2 H_t \right) \tr \left( \Sigma^{\shgd}_t \right) dt + \bigO(\text{Noise})  \nonumber \\
    \leq & - \mu^2  \lVert  \nabla f_t \rVert^2 dt + \frac{\eta}{2} \mathcal{L}_{\mathcal{T}} \tr \left( \Sigma^{\shgd}_t \right) dt + \bigO(\text{Noise}),
\end{align}
where we used that $\tr(\mathbf{A} \mathbf{B}) \leq \tr(\mathbf{A}) \tr(\mathbf{B})$ is $\mathbf{A}$ and $\mathbf{B}$ are real positive semi-definite matrices of the same size. Then, we observe that
\begin{align}
    \E \left[\tr\left(\Sigma^{\shgd}_t \right)\right] & = \E \left[\E_{\bgamma}  \left[ \lVert \nabla \mathcal{H} \left( Z_t \right) -  \nabla \mathcal{H}_{\bgamma} \left( Z_t \right) \rVert_2^2 \right] \right] = v_t,
\end{align}
which implies that
\begin{align}
    d \E \left[H_t \right] & \leq - \mu^2  \E \left[\lVert  \nabla f_t \rVert^2  \right]dt + \frac{\eta}{2} \mathcal{L}_{\mathcal{T}} v_t dt  \nonumber \\
    & = -2 \mu^2  \E \left[ H_t \right]  dt + \frac{\eta}{2} \mathcal{L}_{\mathcal{T}} v_t dt,
\end{align}
which in turn implies that
\begin{equation}
    \E \left[ H_t \right] \leq  e^{-2\mu^2t} \left[ H_0 + \frac{\eta\mathcal{L}_{\mathcal{T}}}{2} \int_0^t v_s  e^{2\mu^2s} ds \right].
\end{equation}
\end{proof}

\begin{corollary} \label{mm:cor:SHGD_Conv}
Under the assumptions of Theorem~\ref{mm:theorem:SHGD_GenConv}, if for $\mathcal{L}_{\mathcal{V}}>0$
\begin{equation}\label{mm:eq:Scaling_Vt_app}
    v_t \leq \mathcal{L}_{\mathcal{V}} \E \left[ H_t \right],
\end{equation}
the solution is
\begin{equation}
    \E \left[H_t \right] \leq  H_0  e^{\left(-2 \mu^2 + \eta \mathcal{L}_{\mathcal{V}} \mathcal{L}_{\mathcal{T}} \right)t}.
\end{equation}
If instead
\begin{equation}\label{mm:eq:Bounded_Vt_app}
    v_t \leq \mathcal{L}_{\mathcal{V}},
\end{equation}
we have
\begin{equation}
    \E \left[ H_t \right] \leq H_0 e^{-2 \mu^2 t} + \left( 1 - e^{-2 \mu^2 t}  \right) \frac{\eta \mathcal{L}_{\mathcal{V}} \mathcal{L}_{\mathcal{T}}}{2 \mu^2}.
\end{equation}
In more generality, if
\begin{equation}
    v_t \leq \mathcal{L}_{\mathcal{V}} \E \left[ H_t \right]^{\alpha},  \quad  \alpha \in [0,1) \cup (1, \infty),
\end{equation}
the solution is even more interesting as:
\begin{enumerate}
    \item If $\alpha>1$, $\E \left[ H_t \right] \rightarrow 0$ as $e^{-2 \mu^2t}$;
    \item If $\alpha<1$, $\E \left[ H_t \right] \rightarrow \left(\frac{\eta \mathcal{L}_{\mathcal{T}}\mathcal{L}_{\mathcal{V}}}{2 \mu^2}\right)^{\frac{1}{1-\alpha}}$.
\end{enumerate}
\end{corollary}

\begin{proof}
Let us first consider the case where, for some $\mathcal{L}_{\mathcal{V}}>0$,
\begin{equation}
    v_t \leq \mathcal{L}_{\mathcal{V}} \E \left[ H_t \right].
\end{equation}
This implies that
\begin{equation}
    d \E \left[ H_t \right] \leq -2 \mu^2  \E \left[ H_t \right] dt + \frac{\eta}{2} \mathcal{L}_{\mathcal{T}} \mathcal{L}_{\mathcal{V}} \E \left[ H_t \right]dt.
\end{equation}
By renaming $r_t :=\E \left[ H_t \right]$, we have
\begin{equation}
    d r_t \leq -2 \mu^2 r_t dt + \eta \mathcal{L}_{\mathcal{T}}\mathcal{L}_{\mathcal{V}}r_t dt,
\end{equation}
which results in
\begin{equation}
    \E \left[ H_t \right] \leq  H_0  e^{\left(-2 \mu^2 + \eta \mathcal{L}_{\mathcal{V}} \mathcal{L}_{\mathcal{T}} \right)t}.
\end{equation}
If instead
\begin{equation}
    v_t \leq \mathcal{L}_{\mathcal{V}},
\end{equation}
we automatically have
\begin{equation}
    \E \left[ H (Z_t) \right] \leq H (Z_0) e^{-2 \mu^2 t} + \left( 1 - e^{-2 \mu^2 t}  \right) \frac{\eta \mathcal{L}_{\mathcal{V}} \mathcal{L}_{\mathcal{T}}}{2 \mu^2}.
\end{equation}
More in general, if we assume that for some $\mathcal{L}_{\mathcal{V}}>0$,
\begin{equation}
    v_t \leq \mathcal{L}_{\mathcal{V}} \E \left[ H_t \right]^{\alpha},
\end{equation}
we have
\begin{equation}
    d r_t \leq -2 \mu^2 r_t dt + \eta \mathcal{L}_{\mathcal{T}}\mathcal{L}_{\mathcal{V}}r_t^{\alpha}dt,
\end{equation}
which implies that for $\alpha \neq 1$:
\begin{equation}
    r_t\leq \sqrt[1-\alpha]{\frac{r_0^{-\alpha} e^{(\alpha-1) 2 \mu^2 t}\left(r_0 2 \mu^2-\eta \mathcal{L}_{\mathcal{T}}\mathcal{L}_{\mathcal{V}}r_0^\alpha\right)+\eta \mathcal{L}_{\mathcal{T}}\mathcal{L}_{\mathcal{V}}}{2 \mu^2}} =: b_t
\end{equation}
In these cases, we have that the bound $b_t$ converges or diverges depending on the magnitude of $\alpha$:
\begin{enumerate}
    \item If $\alpha>1$, $b_t \rightarrow 0$ as $e^{-2 \mu^2t}$;
    \item If $\alpha<1$, $b_t \rightarrow \left(\frac{\eta \mathcal{L}_{\mathcal{T}}\mathcal{L}_{\mathcal{V}}}{2 \mu^2}\right)^{\frac{1}{1-\alpha}}$.
\end{enumerate}
\end{proof}

\begin{corollary}
$\beta$-Error Bound on $F$ and $L$-Lipschitzianity on $\nabla \mathcal{H}_{\gamma^1,\gamma^2}$ and $\nabla \mathcal{H}$, implies that $v_t \leq 8 L^2 \beta^2 \E \left[ H_t \right]$.
\end{corollary}
\begin{proof}
    \begin{align} \label{mm:eq:SHGD_Lip}
    v_t = & \E \left[ \E_{\bgamma}  [\lVert \nabla \mathcal{H}_{\bgamma} \left( Z_t \right) - \nabla \mathcal{H} \left( Z_t \right) \rVert^2_2] \right] = \E \left[ \E_{\bgamma}  [\lVert \nabla \mathcal{H}_{\bgamma} \left( Z_t \right) -\mathcal{H}_{\bgamma} \left( Z^{*} \right) + \nabla \mathcal{H} \left(Z^{*} \right) - \nabla \mathcal{H} \left( Z_t \right) \rVert^2_2] \right]  \nonumber \\
    \leq & 2 \E \left[ \E_{\bgamma}  [\lVert \nabla \mathcal{H}_{\bgamma} \left( Z_t \right) -\mathcal{H}_{\bgamma} \left( Z^{*} \right) \rVert^2_2] \right] + 2 \E \left[\E_{\bgamma}  [\lVert  \nabla \mathcal{H} \left(Z^{*} \right) - \nabla \mathcal{H} \left( Z_t \right) \rVert^2_2] \right]  \leq 4L^2 \E \left[ \lVert Z_t - Z^{*} \rVert^2_2 \right] \nonumber \\
    \leq &  4\beta^2 L^2  \E \left[\lVert F(Z_t) \rVert^2_2 \right]= 8 L^2 \beta^2 \E \left[ H_t \right].
\end{align}
\end{proof}

The following corollary exemplifies the case where $v_t$ is bounded and we achieve convergence only up to a certain ball.
\begin{corollary}
Under the assumptions of Theorem~\ref{mm:thm:SHGD_Dynamic_PIBG}, for $f(x,y) := x^{\top}\mathbf{\Lambda}y$, we have:

\begin{equation}
    \frac{\E \left[\lVert Z_t \rVert^2 \right]}{2} \overset{t \rightarrow \infty}{=} \frac{\eta}{2} \sum_{i=1}^{d} \sigma_i^2 >0.
\end{equation}
\end{corollary}

\begin{proof}
It is easy to see that
\begin{equation}
    \frac{\lVert Z_t \rVert^2}{2} = \sum_{i=1}^{d} \frac{\lVert Z^{i}_t \rVert^2}{2},
\end{equation}
where $Z^i:=(X^i,Y^i)$, and that
\begin{equation}
    d \left(\frac{\lVert Z^{i}_t \rVert^2}{2} \right) = - 2 \lambda_i^2 \frac{\lVert Z^{i}_t \rVert^2}{2} dt + \eta \sigma_i^2 \lambda_i^2 dt + \bigO(\text{Noise}).
\end{equation}
This implies that
\begin{equation}
   d \left( \frac{\E \left[\lVert Z^{i}_t \rVert^2\right]}{2} \right) = - 2 \lambda_i^2 \frac{\E \left[\lVert Z^{i}_t \rVert^2\right]}{2} dt + \eta\sigma_i^2 \lambda_i^2 dt,
\end{equation}
which implies that
\begin{equation}
    \frac{\E \left[\lVert Z^{i}_t \rVert^2\right]}{2} = \frac{\lVert Z^{i}_0 \rVert^2}{2} e^{- 2 \lambda_i^2t}  + (1-e^{- 2 \lambda_i^2t} ) \frac{\eta \sigma_i^2}{2} \overset{t \rightarrow \infty}{\rightarrow} \frac{\eta \sigma_i^2}{2}.
\end{equation}
\end{proof}
Interestingly, one can recover convergence by allowing stepsize schedulers. In the following result, we derive a necessary and sufficient condition to craft such schedulers. Then, we provide two concrete examples.
\begin{corollary}[SHGD Insights] \label{mm:thm:SHGD_Convergence_PIBG_NoG}
Under the assumptions of Theorem~\ref{mm:thm:SHGD_Dynamic_PIBG}, for $f(x,y) := x^{\top}\mathbf{\Lambda}y$, for any positive scheduler $\eta_t$ we have
\begin{equation}
     \frac{\E \left[\lVert Z_t \rVert^2 \right]}{2}= \sum_{i=1}^{d} e^{-2 \lambda^2_i \int_0^t \eta_s ds} \left(\frac{\lVert Z^i_0 \rVert^2}{2} + \eta \sigma_i^2 \lambda_i^2 \int_0^t e^{2 \lambda^2_i \int_0^s\eta_r dr} \eta^2_s ds\right).
\end{equation}
Therefore,
\begin{equation}
    \frac{\E \left[\lVert Z_t \rVert^2 \right]}{2} \overset{t \rightarrow \infty}{\rightarrow}  0 \iff  \int_0^\infty \eta_s ds = \infty \text{ and } \lim_{t \rightarrow \infty} \eta_t = 0.
\end{equation}
In particular,
\begin{enumerate}
    \item $\eta_t=1$ implies that \begin{equation}
     \frac{\E \left[\lVert Z_t \rVert^2 \right]}{2} \overset{t \rightarrow \infty}{=} \frac{\eta}{2} \sum_{i=1}^{d} \sigma_i^2 >0;
     \end{equation}
     \item $\eta_t = \frac{1}{(t+1)^{\gamma}}$ for $\gamma \in \{0.5, 1\}$, $\frac{\E \left[\lVert Z_t \rVert^2 \right]}{2} \rightarrow 0$;
     \item $\eta_t = \frac{1}{(t+1)^2}$, $\frac{\E \left[\lVert Z_t \rVert^2 \right]}{2} \nrightarrow 0$.
\end{enumerate}
\end{corollary}

\begin{proof}
For $f(x,y):= x^{\top}\mathbf{\Lambda}y$, with the noise on gradient assumption, the SDE when we include a scheduler $\eta_t$ is
    \begin{align}
    d Z_t =\mathbf{A}Z_t \eta_t dt + \sqrt{\eta} \eta_t \sigma \mathbf{B} d W_t,
    \end{align}
where
\begin{equation}
    \mathbf{A}= \left[\begin{array}{ll} -\mathbf{\Lambda}^2 & \mathbf{0}_d  \\  \mathbf{0}_d  &  -\mathbf{\Lambda}^2  \end{array}\right] \quad \text{ and } \quad \mathbf{B} = \left[\begin{array}{ll} \mathbf{0}_d &\mathbf{\Lambda}  \\\mathbf{\Lambda}  & \mathbf{0}_d  \end{array}\right].
\end{equation}

Therefore,
\begin{equation}
        d \left( \frac{\lVert Z^{i}_t \rVert^2}{2} \right)  = - 2 \lambda_i^2 \eta_t \frac{\lVert Z^{i}_t \rVert^2}{2} dt + \eta \sigma_i^2 \lambda_i^2 \eta_t^2 dt + \bigO(\text{Noise}),
\end{equation}
which implies that
\begin{equation}
        d \left(\frac{\E \left[\lVert Z^{i}_t \rVert^2\right]}{2} \right) = - 2 \lambda_i^2 \frac{\E \left[\lVert Z^{i}_t \rVert^2\right]}{2} \eta_t dt + \eta\sigma_i^2 \lambda_i^2 \eta_t^2dt,
\end{equation}
which ultimately implies that
\begin{equation}
     \frac{\E \left[\lVert Z^{i}_t \rVert^2\right]}{2}=  e^{-2 \lambda^2_i \int_0^t \eta_s ds} \left(\frac{\lVert Z^i_0 \rVert^2}{2} + \eta \sigma_i^2 \lambda_i^2 \int_0^t e^{2 \lambda^2_i \int_0^s\eta_r dr} \eta^2_s ds\right).
\end{equation}

Let us write out the necessary conditions for this quantity to go to 0:
\begin{enumerate}
    \item For the first part, $ e^{-2 \lambda^2_i \int_0^t \eta_s ds} \frac{\lVert Z^i_0 \rVert^2}{2}$ goes to $0$, if and only if $\int_0^\infty \eta_s ds  = \infty$;
    \item For the second part, we need $\eta \sigma_i^2\lambda_i^2  e^{-2 \lambda^2_i \int_0^t \eta_s ds} \int_0^t e^{2 \lambda^2_i\int_0^s\eta_r dr} \eta^2_s ds$ to go to $0$ as well.
\end{enumerate}

Let us rewrite the second condition in a more convenient way:
\begin{align}
     & \eta \sigma_i^2\lambda_i^2  e^{-2 \lambda^2_i \int_0^t \eta_s ds} \int_0^t e^{2 \lambda^2_i\int_0^s\eta_r dr} \eta^2_s ds =  \eta \sigma_i^2\lambda_i^2 \frac{\int_0^t e^{2 \lambda^2_i\int_0^s\eta_r dr} \eta^2_s ds}{e^{2 \lambda^2_i \int_0^t \eta_s ds}}.
\end{align}
Since $\int_0^\infty \eta_s ds  = \infty$, both the numerator and denominator diverge. Therefore, we can use L'Hôpital's rule:
\begin{align}
    \lim_{t \rightarrow \infty} \eta \sigma_i^2\lambda_i^2 \frac{\int_0^t e^{2 \lambda^2_i\int_0^s\eta_r dr} \eta^2_s ds}{e^{2 \lambda^2_i \int_0^t \eta_s ds}} = \lim_{t \rightarrow \infty} \eta \sigma_i^2\lambda_i^2 \frac{e^{2 \lambda^2_i\int_0^t\eta_s ds} \eta^2_t}{e^{2 \lambda^2_i \int_0^t \eta_s ds} 2 \lambda^2_i \eta_t} = \lim_{t \rightarrow \infty} \frac{\eta \sigma_i^2}{2} \eta_t,
\end{align}
which converges to $0$, if and only if $ \lim_{t \rightarrow \infty} \eta_t =0$.

Note that, if the first condition is violated, the first component does not go to $0$. If the second condition is not satisfied, the second component does not go to $0$.

In particular,
\begin{enumerate}
    \item $\eta_t = \frac{1}{t+1} \text{ and } 2 \lambda_i^2\neq 1 \implies \frac{\E \left[\lVert Z^{i}_t \rVert^2\right]}{2} = \frac{(t+1)^{-2 \lambda_i^2-1}\left(\frac{\lVert Z^{i}_0 \rVert^2}{2}(2 \lambda_i^2-1)(t+1)+\eta \sigma_i^2\lambda_i^2\left((t+1)^{2 \lambda_i^2}-t-1\right)\right)}{2 \lambda_i^2-1} \overset{t \rightarrow \infty}{\rightarrow} 0$;
    \item $\eta_t = \frac{1}{t+1} \text{ and } 2 \lambda_i^2 = 1 \implies \frac{\E \left[\lVert Z^{i}_t \rVert^2\right]}{2} = \frac{\frac{\lVert Z^{i}_0 \rVert^2}{2}+\eta \sigma_i^2\lambda_i^2 \log (t+1)}{t+1} \overset{t \rightarrow \infty}{\rightarrow} 0$;
    \item $\eta_t = \frac{1}{\sqrt{t+1}} \implies \frac{\E \left[\lVert Z^{i}_t \rVert^2\right]}{2} = e^{-4 \lambda_i^2 \sqrt{t+1}} \left( \frac{\lVert Z^{i}_0 \rVert^2}{2} e^{4 \lambda_i^2 }  + 2 \eta \sigma_i^2\lambda_i^2 \left( Ei(4 \lambda_i^2 \sqrt{t+1}) - Ei(4 \lambda_i^2) \right) \right) \overset{t \rightarrow \infty}{\rightarrow} 0$;
    \item $\eta_t = \frac{1}{(t+1)^2} \implies \frac{\E \left[\lVert Z^{i}_t \rVert^2\right]}{2} = \frac{\lVert Z^{i}_0 \rVert^2}{2} e^{-\frac{2 \lambda_i^2 t}{t+1}}-\eta \sigma_i^2\lambda_i^2 \left(\frac{\left(4 \lambda_i^4+4 \lambda_i^2+2\right) e^{-\frac{2 \lambda_i^2 t}{t+1}}}{8 \lambda_i^6}+\frac{\left(4 \lambda_i^4+4 \lambda_i^2(t+1)+2(t+1)^2\right)}{8 \lambda_i^6(t+1)^2} \right) \overset{t \nrightarrow \infty}{\rightarrow} 0$.
\end{enumerate}
\end{proof}

Now we study a case where the noise structure itself is enough to guarantee the convergence. In this case, $v_t$ scales with $\E[H_t]$.
\begin{corollary}[Noise on Data] \label{mm:thm:SHGD_Convergence_PIBG_NoM}
For $f(x,y) = x^{\top} \E_{\xi}  \left[ \mathbf{\Lambda}_{\xi} \right] y$ such that $\mathbf{\Lambda}_{\xi}$ is diagonal, we have
\begin{enumerate}
    \item $\E \left[ Z_t\right] = \mathbf{\Tilde{E}}(t) z \overset{t \rightarrow \infty}{=} 0$;
    \item $\frac{\E \left[\lVert Z_t \rVert^2 \right]}{2} = \sum_{i=1}^{d} \frac{\lVert Z^i_0 \rVert^2}{2} e^{- \left(2 \lambda^2_i - \eta \sigma_i^2 \left(2 \lambda_1^2 + \sigma_i^2\right) \right) t}$.
\end{enumerate}
In particular, $\frac{\E \left[\lVert Z_t \rVert^2 \right]}{2} \rightarrow 0 $ if $\eta < \frac{2 \lambda^2_i}{\sigma_i^2 \left(2 \lambda_1^2 + \sigma_i^2\right)}, \quad \forall i$.
\end{corollary}

\begin{proof}
The derivation of the SDE is straightforward and the formula is
\begin{align}
    d Z_t =\mathbf{A}Z_t dt + \sqrt{\eta} \mathbf{B} d W_t,
\end{align}
where
\begin{equation}
    \mathbf{A}= \left[\begin{array}{ll} -\mathbf{\Lambda}^2 & \mathbf{0}_d  \\  \mathbf{0}_d  &  -\mathbf{\Lambda}^2 \end{array}\right] \quad \text{and} \quad \mathbf{B}\mathbf{B}^{\top} = \left[\begin{array}{ll} 2\mathbf{\Lambda}^2 \circ  \Sigma^2 + \Sigma^4 & 2\mathbf{\Lambda}^2 \circ  \Sigma^2 + \Sigma^4  \\ 2\mathbf{\Lambda}^2 \circ  \Sigma^2 + \Sigma^4  & 2\mathbf{\Lambda}^2 \circ  \Sigma^2 + \Sigma^4  \end{array}\right] \circ \left[\begin{array}{ll} \diag(X_t \circ X_t) & \diag(X_t \circ Y_t)  \\ \diag(X_t \circ Y_t)  & \diag(Y_t \circ Y_t)  \end{array}\right].
\end{equation}
It is easy to see that
\begin{equation}
    \frac{\lVert Z_t \rVert^2}{2} = \sum_{i=1}^{d} \frac{\lVert Z^{i}_t \rVert^2}{2},
\end{equation}
where $Z^i:=(X^i,Y^i)$, and that
\begin{equation}
   d \left( \frac{\E \left[\lVert Z^{i}_t \rVert^2\right]}{2} \right)= - 2 \lambda_i^2 \frac{\E \left[\lVert Z^{i}_t \rVert^2\right]}{2} dt + \eta \sigma_i^2 (2 \lambda_i^2 + \sigma_i^2)  \frac{\E \left[\lVert Z^{i}_t \rVert^2\right]}{2} dt,
\end{equation}
which ultimately implies that
\begin{equation}
     \frac{\E \left[\lVert Z^{i}_t \rVert^2\right]}{2} = \frac{\lVert Z^i_0 \rVert^2}{2} e^{- \left(2 \lambda^2_i - \eta \sigma_i^2 \left(2 \lambda_1^2 + \sigma_i^2\right) \right) t}.
\end{equation}
Empirical validation of this result is provided on the left of Figure~\ref{mm:fig:VarianceAndNoM}.
\end{proof}

\subsection{SEG}
\begin{lemma}[Dynamics of Hamiltonian] \label{mm:thm:SEG_DynHamil}
Let $Z_t$ be the solution of the SEG SDE. Then,
\begin{equation}
    \E\left[\dot H_t\right] = - \E\left[\nabla H_t^{\top} F^{\seg}_t\right] + \frac{\eta}{2} \tr\left(\E\left[\Sigma^{\seg}_t\nabla^2 H_t\right]\right).
\end{equation}
Under the additional assumption that $\E_{\bgamma} \left[ \nabla F_{\bgamma}(Z_t)F_{\bgamma}(Z_t) \right] = \nabla F(Z_t) F(Z_t) $, the formula simplifies and is
    \begin{align}
      d \E \left[ H_t \right]  = &  - \E \left[F_t^{\top} (\nabla F_t - \rho (\nabla F_t)^2 ) F_t \right] dt + \frac{\eta}{2} \tr\left(\E\left[\Sigma^{\seg}_t\nabla^2 H_t\right]\right)dt.
    \end{align}
\end{lemma}

\begin{proof}
The SDE for SEG is
\begin{align}
    d Z_t = - F^{\seg}\left( Z_t \right) dt  + \sqrt{\eta} \sqrt{\Sigma^{\seg}_t}d W_{t}.
\end{align}
Therefore, by Itô's Lemma we have
\begin{align}
      d   \E_{\bgamma} \left[ \mathcal{H}_{\bgamma}\left( Z_t \right) \right] = &  - \nabla \E_{\bgamma} \left[ \mathcal{H}_{\bgamma} \left( Z_t \right)\right]^{\top} F^{\seg}  dt  + \frac{\eta}{2} \tr \left(  \sqrt{\Sigma^{\seg}_t}  \nabla^2 \E_{\bgamma} \left[ \mathcal{H}_{\bgamma} \left( Z_t \right)\right]  \sqrt{\Sigma^{\seg}_t}  \right)dt + \bigO(\text{Noise}).
\end{align}
Therefore,
\begin{align}
  \E\left[\dot H_t\right] = - \E\left[\nabla H_t^{\top} F^{\seg}_t\right] + \frac{\eta}{2} \tr\left(\E\left[\Sigma^{\seg}_t\nabla^2 H_t\right]\right).
\end{align}

\end{proof}


\begin{theorem}[SEG General Convergence] \label{mm:theorem:SEG_GenConv}
Consider the solution $Z_t$ of the SEG SDE with $\gamma^1\ne\gamma^2$. Let $v_t := \E \left[\E_{\bgamma}  \left[\lVert  F^{\seg}\left( Z_t \right) - F^{\seg}_{\bgamma}\left( Z_t \right) \rVert_2^2 \right]\right]$ measure the error in $ F^{\seg}$, in expectation over the whole randomness up to time $t$. Suppose that:
\begin{enumerate}
    \item The smallest eigenvalue (in absolute value) $\mu_{\rho}$ of $\mathbf{M}(z)$ is non-zero, where $\mathbf{M}(z) = \diag(\mathbf{M}_{1,1}(z),\mathbf{M}_{2,2}(z))$, with $\mathbf{M}_{1,1}(z):=  \nabla^2 f_{xx}(z)+\rho \left( \nabla^2 f_{xy}(z) \nabla^2 f_{xy}(z)^T  - (\nabla^2 f_{xx}(z))^2  \right)$, and $\mathbf{M}_{2,2}(z):= -\nabla^2 f_{yy}(z)+\rho \left( \nabla^2 f_{xy}(z) \nabla^2 f_{xy}(z)^T  - (\nabla^2 f_{yy}(z))^2  \right)$;
    \item $\tr \left(\nabla^2 H (z) \right) < \mathcal{L}_{\mathcal{T}}$, for all $z\in\R^{2d}$.
\end{enumerate}
Then,
\begin{equation}
    \E \left[ H_t\right] \leq  e^{-2\mu_{\rho}^2t} \left[ H_0 + \frac{\eta\mathcal{L}_{\mathcal{T}}}{2} \int_0^t v_s  e^{2\mu_{\rho}^2 s} ds \right].
\end{equation}
\end{theorem}

\begin{proof}
From the previous theorem, we have that
\begin{align}
  d  \E \left[ H_t \right]  = &  - \E \left[F_t^{\top} (\nabla F_t - \rho (\nabla F_t)^2 ) F_t \right] dt + \frac{\eta}{2} \tr\left(\E\left[\Sigma^{\seg}_t\nabla^2 H_t\right]\right)dt.
\end{align}
After observing that
\begin{equation}
    F^{\top}(z) (\nabla F(z) - \rho (\nabla F(z))^2 ) F(z)  = F(z)^{\top}\mathbf{M}(z) F(z).
\end{equation}
We have that
\begin{align}
    d  \E \left[H_t \right]  = &  - \E \left[F^{\top}_t (\nabla F_t - \rho (\nabla F_t)^2 ) F_t \right] dt + \frac{\eta}{2} \tr\left(\E\left[\Sigma^{\seg}_t\nabla^2 H_t\right]\right)dt \nonumber \\
   = & - \E \left[F^{\top}_t\mathbf{M}_t F_t \right] dt + \frac{\eta}{2} \tr\left(\E\left[\Sigma^{\seg}_t\nabla^2 H_t\right]\right)dt\nonumber \\
   \leq &  - \mu_{\rho}^2 \E \left[ \lVert F_t \rVert_2^2 \right] dt + \frac{\eta}{2} \E \left[\tr \left(\nabla^2 H_t \right)\tr\left(\Sigma^{\seg}_t \right) \right] dt \nonumber \\
    \leq &  - \mu_{\rho}^2 \E \left[ \lVert F_t \rVert_2^2 \right] dt  + \frac{\eta \mathcal{L}_{\mathcal{T}}}{2} \E \left[\tr\left(\Sigma^{\seg}_t \right) \right] dt,
\end{align}
where we used that $\tr(\mathbf{A} \mathbf{B}) \leq \tr(\mathbf{A}) \tr(\mathbf{B})$ is $\mathbf{A}$ and $\mathbf{B}$ are  real positive semi-definite matrices of the same size. Then, we observe that
\begin{align}
    \E \left[\tr\left(\Sigma^{\seg}_t \right) \right] & =\E \left[\E_{\bgamma} \left[ \lVert  (F(Z_t) - F_{\gamma^1}(Z_t) - \rho \left( \nabla F(Z_t) F(Z_t) - \nabla F_{\gamma^1}(Z_t) F_{\gamma^2}(Z_t) \right) ) \rVert^2 \right]\right] = v_t,
\end{align}
which implies that
\begin{align}
    d  \E \left[ H_t \right] & \leq - \mu_{\rho}^2 \E \left[ \lVert  F_t \rVert^2 \right] dt + \frac{\eta}{2} \mathcal{L}_{\mathcal{T}} v_t dt \nonumber \\
    & = -2 \mu_{\rho}^2  \E \left[ H_t \right]  dt + \frac{\eta}{2} \mathcal{L}_{\mathcal{T}} v_t dt,
\end{align}
which in turn implies that
\begin{equation}
    \E \left[ H_t \right] \leq  e^{-2\mu_{\rho}^2t} \left[ H_0 + \frac{\eta\mathcal{L}_{\mathcal{T}}}{2} \int_0^t v_s  e^{2\mu_{\rho}^2s} ds \right].
\end{equation}
\end{proof}

\begin{corollary} \label{mm:cor:SEG_Conv}
Under the assumptions of Theorem~\ref{mm:theorem:SEG_GenConv}, if for $\mathcal{L}_{\mathcal{V}}>0$
\begin{equation}\label{mm:eq:SEG_Scaling_Vt_app}
    v_t \leq \mathcal{L}_{\mathcal{V}} \E \left[ H_t \right],
\end{equation}
the solution is
\begin{equation}
    \E \left[H_t \right] \leq  H_0  e^{\left(-2 \mu_{\rho}^2 + \eta \mathcal{L}_{\mathcal{V}} \mathcal{L}_{\mathcal{T}} \right)t}.
\end{equation}
If instead
\begin{equation}\label{mm:eq:SEG_Bounded_Vt_app}
    v_t \leq \mathcal{L}_{\mathcal{V}},
\end{equation}
we have
\begin{equation}
    \E \left[ H_t \right] \leq H_0 e^{-2 \mu_{\rho}^2 t} + \left( 1 - e^{-2 \mu_{\rho}^2 t}  \right) \frac{\eta \mathcal{L}_{\mathcal{V}} \mathcal{L}_{\mathcal{T}}}{2 \mu_{\rho}^2}.
\end{equation}
More in general, if
\begin{equation}
    v_t \leq \mathcal{L}_{\mathcal{V}}\E \left[ H_t \right]^{\alpha}, \quad \mathcal{L}_{\mathcal{V}}>0,  \quad  \alpha \in [0,1) \cup (1, \infty).
\end{equation}
The solution is even more interesting:
\begin{enumerate}
    \item If $\alpha>1$, $\E \left[ H_t \right] \rightarrow 0$ as $e^{-2 \mu_{\rho}^2t}$;
    \item If $\alpha<1$, $\E \left[ H_t \right] \rightarrow \left(\frac{\eta \mathcal{L}_{\mathcal{T}}\mathcal{L}_{\mathcal{V}}}{2 \mu_{\rho}^2}\right)^{\frac{1}{1-\alpha}}$.
\end{enumerate}
\end{corollary}
\begin{proof}
The proof is the same as Corollary~\ref{mm:cor:SHGD_Conv} where we substitute $\mu$ with $\mu_{\rho}$.
\end{proof}

\begin{corollary}
$\kappa_1$-Lipschitzianity on $F_{\gamma^1}$, $\kappa_2$-Lipschitzianity on $\nabla F_{\gamma^1} F_{\gamma^2}$, and $\beta$-Error Bound on $F$, implies that $v_t \leq 16 \beta^2 (\kappa_1^2 + \rho^2 \kappa_2^2) \E\left[ H_t \right]$.
\end{corollary}
\begin{proof}
\begin{align}
    v_t  & = \E \left[ \E_{\bgamma} \left[\lVert F\left( Z_t \right)  - F_{\gamma^1}\left( Z_t \right)  - \rho \left( \nabla F\left( Z_t \right)  F\left( Z_t \right)  - \nabla F_{\gamma^1}\left( Z_t \right)  F_{\gamma^2}\left( Z_t \right)  \right)  \rVert^2\right]\right]\nonumber \\
    &  \leq 2\E \left[ \E_{\gamma^1} \left[\lVert  F\left( Z_t \right) - F_{\gamma^1}\left( Z_t \right) \rVert^2 \right] \right] + 2 \rho^2 \E \left[ \E_{\bgamma} \left[\lVert   \nabla F\left( Z_t \right) F\left( Z_t \right) - \nabla F_{\gamma^1}\left( Z_t \right) F_{\gamma^2}\left( Z_t \right)  \rVert^2 \right] \right] \nonumber \\
    & \leq 8(\kappa_1^2 + \rho^2 \kappa_2^2) \E [\lVert Z_t - Z^{*}  \rVert^2_2] \leq 8\beta^2(\kappa_1^2 + \rho^2 \kappa_2^2) \E [\lVert F(Z_t) \rVert^2_2] = 16 \beta^2 (\kappa_1^2 + \rho^2 \kappa_2^2) \E\left[ H_t \right].
\end{align}
\end{proof}
The following corollary exemplifies the case where $v_t$ is bounded and we achieve convergence only up to a certain ball, and that selecting a proper $\rho$ has a crucial role: If it is too large, it might increase the suboptimality of the algorithm.
\begin{corollary}
Under the assumptions of Theorem~\ref{mm:thm:SEG_Dynamic_PIBG}, for $f(x,y) := x^{\top}\mathbf{\Lambda}y$, we have:
\begin{equation}
    \frac{\E \left[\lVert Z_t \rVert^2 \right]}{2} \overset{t \rightarrow \infty}{=} \eta \sum_{i=1}^{d} \sigma_i^2 \frac{1 + \rho^2 \lambda_i^2}{2\rho \lambda_i^2}>0.
\end{equation}
\end{corollary}
\begin{proof}
It is easy to see that:
\begin{equation}
    \frac{\lVert Z_t \rVert^2}{2} = \sum_{i=1}^{d} \frac{\lVert Z^{i}_t \rVert^2}{2},
\end{equation}
where $Z^i:=(X^i,Y^i)$, and that
\begin{equation}
    d \left( \frac{\lVert Z^{i}_t \rVert^2}{2} \right)  = - 2 \rho \lambda_i^2 \frac{\lVert Z^{i}_t \rVert^2}{2} dt + \eta \sigma_i^2 (1 + \rho^2\lambda_i^2) dt + \bigO(\text{Noise}).
\end{equation}
This implies that
\begin{equation}
    d \left( \frac{\E \left[\lVert Z^{i}_t \rVert^2\right]}{2} \right) = - 2 \rho \lambda_i^2 \frac{\E \left[\lVert Z^{i}_t \rVert^2\right]}{2} dt + \eta\sigma_i^2 (1 + \rho^2\lambda_i^2) dt.
\end{equation}
Which implies that
\begin{equation}
    \frac{\E \left[\lVert Z^{i}_t \rVert^2\right]}{2} = \frac{\lVert Z^{i}_0 \rVert^2}{2} e^{- 2 \rho \lambda_i^2t}  + (1-e^{- 2 \lambda_i^2t} ) \frac{\eta \sigma_i^2}{2} \frac{(1 + \rho^2\lambda_i^2)}{\rho \lambda_i^2}\overset{t \rightarrow \infty}{\rightarrow} \eta \sigma_i^2 \frac{(1 + \rho^2\lambda_i^2)}{2\rho \lambda_i^2}.
\end{equation}
\end{proof}

Interestingly, one can recover convergence by allowing stepsize schedulers. In the following result, we derive a necessary and sufficient condition to craft such schedulers. Then, we provide two concrete examples.
\begin{corollary}[SEG Insights] \label{mm:thm:SEG_Convergence_PIBG_NoG}
Under the assumptions of Theorem~\ref{mm:thm:SEG_Dynamic_PIBG}, for $f(x,y) := x^{\top}\mathbf{\Lambda}y$, for any positive schedulers $\eta_t$ and $\rho_t$ we have
\begin{equation}
     \frac{\E \left[\lVert Z_t \rVert^2 \right]}{2}= \sum_{i=1}^{d} e^{-2 \lambda^2_i \rho \int_0^t \eta_s \rho_s ds} \left(\frac{\lVert Z^i_0 \rVert^2}{2} + \eta \sigma_i^2  \int_0^t e^{2 \lambda^2_i \rho\int_0^s\eta_r \rho_r dr} \eta^2_s (1 + \lambda_i^2 \rho^2 \rho^2_s) ds\right).
\end{equation}
Therefore,
\begin{equation}
    \frac{\E \left[\lVert Z_t \rVert^2 \right]}{2} \overset{t \rightarrow \infty}{\rightarrow}  0 \iff  \int_0^\infty \eta_s \rho_s ds = \infty \text{ and } \lim_{t \rightarrow \infty} \eta_t \rho_t = \lim_{t \rightarrow \infty} \frac{\eta_t}{\rho_t} = 0.
\end{equation}
In particular,
\begin{enumerate}
    \item $\eta_t=\rho_t=1$ implies that \begin{equation}
      \frac{\E \left[\lVert Z_t \rVert^2 \right]}{2} \overset{t \rightarrow \infty}{=} \eta \sum_{i=1}^{d} \sigma_i^2 \frac{1 + \rho^2 \lambda_i^2}{2\rho \lambda_i^2}>0;
     \end{equation}
     \item $\eta_t = \frac{1}{(t+1)^{\gamma}}$ and $\rho_t=1$, $\gamma \in \{0.5, 1\}$, $\frac{\E \left[\lVert Z_t \rVert^2 \right]}{2} \rightarrow 0$;
     \item $\eta_t = \frac{1}{(t+1)^2}$ and $\rho_t=1$, $\frac{\E \left[\lVert Z_t \rVert^2 \right]}{2} \nrightarrow 0$.
\end{enumerate}
\end{corollary}

\begin{proof}
In this case, the SDE when we include the schedulers $\eta_t$ and $\rho_t$ is
\begin{align}
    d Z_t =\mathbf{A}Z_t \eta_t dt + \sqrt{\eta} \eta_t \sigma \mathbf{B} d W_t
\end{align}
where
\begin{equation}
    \mathbf{A}= \left[\begin{array}{ll} - \rho \rho_t\mathbf{\Lambda}^2 & -\mathbf{\Lambda}  \\ \mathbf{\Lambda}  &  -\rho \rho_t\mathbf{\Lambda}^2  \end{array}\right] \quad \text{ and } \quad \mathbf{B} = \left[\begin{array}{ll} \mathbf{I}_d & - \rho \rho_t\mathbf{\Lambda}  \\ \rho \rho_t\mathbf{\Lambda}  & \mathbf{I}_d  \end{array}\right].
\end{equation}
Therefore,
\begin{equation}
    d \left( \frac{\lVert Z^{i}_t \rVert^2}{2}\right)  = - 2 \rho \lambda_i^2 \rho_t \eta_t \frac{\lVert Z^{i}_t \rVert^2}{2} dt + \eta \sigma_i^2 \left( 1 + \lambda_i^2 \rho^2 \rho_t^2 \right) \eta_t^2 dt + \bigO(\text{Noise}),
\end{equation}
which implies that
\begin{equation}
    d \left( \frac{\E \left[\lVert Z^{i}_t \rVert^2\right]}{2} \right) = - 2 \rho \lambda_i^2 \rho_t \eta_t  \frac{\E \left[\lVert Z^{i}_t \rVert^2\right]}{2} dt + \eta \sigma_i^2 \left( 1 + \lambda_i^2 \rho^2 \rho_t^2 \right) \eta_t^2 dt,
\end{equation}
which implies that
\begin{equation}
     \frac{\E \left[\lVert Z^{i}_t \rVert^2\right]}{2}=  e^{-2 \lambda^2_i \rho \int_0^t \eta_s \rho_s ds} \left(\frac{\lVert Z^i_0 \rVert^2}{2} + \eta \sigma_i^2  \int_0^t e^{2 \lambda^2_i \rho\int_0^s\eta_r \rho_r dr} \eta^2_s (1 + \lambda_i^2 \rho^2 \rho^2_s) ds\right).
\end{equation}
With arguments similar to Corollary~\ref{mm:thm:SHGD_Convergence_PIBG_NoG}, the necessary and sufficient conditions for convergence are the following:
\begin{enumerate}
    \item For the first part $ e^{-2 \lambda^2_i \int_0^t \rho_s \eta_s ds} \frac{\lVert Z^i_0 \rVert^2}{2}$ to go to $0$, we need $\int_0^\infty \eta_s \rho_s ds  =\infty$;
    \item For the second part to go to $0$, we need both $\frac{\eta_t}{\rho_t}$ and $\eta_t \rho_t$ to go to 0.
\end{enumerate}
For the schedulers above, the proofs of their convergence or divergence are the same as Corollary~\ref{mm:thm:SHGD_Convergence_PIBG_NoG} with different constants.
\end{proof}

Now we study a case where the noise structure itself is enough to guarantee the convergence. In this case, $v_t$ scales with $H_t$.
\begin{corollary}[SEG Insights] \label{mm:thm:SEG_Convergence_PIBG_NoM}
For $f(x,y) = x^{\top} \E_{\xi}  \left[ \mathbf{\Lambda}_{\xi} \right] y$ such that $\mathbf{\Lambda}_{\xi}$ is diagonal, we have
\begin{enumerate}
    \item $\E \left[ Z_t\right] = \mathbf{\Tilde{E}}(t) \mathbf{\Tilde{R}}(t) z \overset{t \rightarrow \infty}{=} 0$;
    \item $\frac{\E \left[\lVert Z_t \rVert^2 \right]}{2} = \sum_{i=1}^{d} \frac{\lVert Z^i_0 \rVert^2}{2} e^{- \left(2 \rho \lambda^2_i - \eta \sigma_i^2 \left( 1 + \rho^2\left(2 \lambda_1^2 + \sigma_i^2\right)\right) \right) t}$.
\end{enumerate}
In particular, $\frac{\E \left[\lVert Z_t \rVert^2 \right]}{2} \rightarrow 0 $ if $2 \rho \lambda^2_i - \eta \sigma_i^2 \left( 1 + \rho^2\left(2 \lambda_1^2 + \sigma_i^2\right)\right)>0, \forall i$.
\end{corollary}
\begin{proof}
The derivation of the SDE is straightforward and is
\begin{align}
    d Z_t =\mathbf{A}Z_t dt + \sqrt{\eta} \mathbf{B} d W_t,
\end{align}
where
\begin{equation}
    \mathbf{A}= \left[\begin{array}{ll} - \rho\mathbf{\Lambda}^2 & -\mathbf{\Lambda} \\ \mathbf{\Lambda}  & - \rho\mathbf{\Lambda}^2  \end{array}\right] \text{ and } \mathbf{B}\mathbf{B}^{\top} = \left[\begin{array}{ll}  \Sigma^2  &  \Sigma^2  \\  \Sigma^2  &  \Sigma^2  \end{array}\right] \circ \left[\begin{array}{ll} D_{1,1}  & D_{1,2}  \\ D_{2,1}  & D_{2,2}  \end{array}\right],
\end{equation}
where
\begin{align}
    & D_{1,1} := \diag((Y_t + \rho\mathbf{\Lambda} X_t) \circ (Y_t + \rho\mathbf{\Lambda} X_t) + \rho^2 \Sigma^2 \circ (\mathbf{\Lambda}^2 + \Sigma^2) \circ Y_t\circ Y_t), \\
    &  D_{2,2} := \diag((X_t - \rho\mathbf{\Lambda} Y_t) \circ (X_t - \rho\mathbf{\Lambda} Y_t) + \rho^2 \Sigma^2 \circ (\mathbf{\Lambda}^2 + \Sigma^2) \circ X_t\circ X_t),
\end{align}
and $D_{1,2}$ and $D_{2,1}$ do not matter for this calculation.

It is easy to see that
\begin{equation}
    \frac{\lVert Z_t \rVert^2}{2} = \sum_{i=1}^{d} \frac{\lVert Z^{i}_t \rVert^2}{2},
\end{equation}
where $Z^i:=(X^i,Y^i)$, and that
\begin{equation}
    d \left( \frac{\E \left[\lVert Z^{i}_t \rVert^2\right]}{2} \right)  = - 2 \rho \lambda_i^2 \frac{\E \left[\lVert Z^{i}_t \rVert^2\right]}{2} dt + \eta \sigma_i^2 ( 1 + \rho(2 \lambda_i^2 + \sigma_i^2))  \frac{\E \left[\lVert Z^{i}_t \rVert^2\right]}{2} dt,
\end{equation}
which ultimately implies that
\begin{equation}
     \frac{\E \left[\lVert Z^{i}_t \rVert^2\right]}{2} = \frac{\lVert Z^i_0 \rVert^2}{2} e^{- \left(2 \rho \lambda^2_i - \eta \sigma_i^2 \left( 1 + \rho^2\left(2 \lambda_1^2 + \sigma_i^2\right)\right) \right) t}.
\end{equation}
Empirical validation of this result is provided on the left of Figure~\ref{mm:fig:VarianceAndNoM}.
\end{proof}

\section{Experiments} \label{mm:app:Experiments}

In this section, we provide the details of the experiments we carried out to validate the theoretical results derived in the chapter. We highlight that since we always use diagonal matrices, it is enough to validate our results in two dimensions.

In the following, the choice of the initialization points does not have a special reason. When there is one, it is explained in the respective paragraphs.

\subsection{SDE Validation: Figure~\ref{mm:fig:SDEs}}
In this subsection, we provide the details to replicate the experiments shown in Figure~\ref{mm:fig:SDEs}. The objective is to provide empirical validation to Theorem~\ref{mm:thm:SEG_SDE_Insights} and~\ref{mm:thm:SHGD_SDE_Insights}: The trajectories of the simulated SDEs match that of the respective algorithms averaged over $5$ runs.

\paragraph{SGDA.} This paragraph refers to the \textit{left} of Figure~\ref{mm:fig:SDEs}. Inspired by \textbf{Example 5.2} in \citep{hsieh2019convergence}, we use $f(x,y) := x(y-0.45) + \phi(x) - \phi(y)$ where $\phi(z):=\frac{1}{4}z^2 - \frac{1}{2}z^4  + \frac{1}{6}z^6$. In the figure, we show the comparison between the average of $5$ realizations of the trajectories of SGDA with the average of $5$ simulations of the trajectories of the SDE of SGDA.

For each of the $5$ trajectories of SGDA, we initialize each trajectory at $(x_0,y_0)=(2.0,2.0)$ because this point is outside of the limit cycle that surrounds the optimal saddle point. We use a stepsize $\eta=0.01$, and run the optimizer for $N=10000$ iterations. The noise used to perturb the gradients is $Z \sim \mathcal{N}(0, \sigma \mathbf{I}_{2})$ and $\sigma = 1.0$. Each trajectory is run with a different random seed.

For each of the $5$ trajectories of the SDE of SGDA, we initialize each trajectory at $(x_0,y_0)=(2.0,2.0)$, use a discretization step $dt= \frac{\eta}{10} = 0.001$ for the Euler–Maruyama method, and integrate the system for $N=100000$ iterations. The noise used to perturb the gradients is $Z \sim \mathcal{N}(0, \sigma \mathbf{I}_{2})$ and $\sigma = 1.0$. Each trajectory is run with a different random seed.

\paragraph{SHGD.} This paragraph refers to the \textit{center-left} of Figure~\ref{mm:fig:SDEs}. As a variation on \textbf{Example 5.1} and \textbf{Example 5.2} in \citep{hsieh2019convergence}, we use $f(x,y) := xy + \phi(x) - \phi(y)$ where $\phi(z):=\frac{1}{2}z^2 - \frac{1}{4}z^4  + \frac{1}{6}z^6 - \frac{1}{8}z^8$. In the figure, we show the comparison between the average of $5$ realizations of the trajectories of SHGD with the average of $5$ simulations of the trajectories of the SDE of SHGD.

For each of the $5$ trajectories of SHGD, we initialize each trajectory at $(x_0,y_0)=(0.7,0.7)$. Given the extreme nonlinearity of this landscape, this initial point allows the use of sizeable stepsizes: we use a stepsize $\eta=0.0001$. Going further away from $(0,0)$ would require extremely smaller stepsizes to avoid numerical instabilities. We run the optimizer for $N=100000$ iterations. The noise used to perturb the gradients is $Z \sim \mathcal{N}(0, \sigma \mathbf{I}_{2})$ and $\sigma = 1.0$. Each trajectory is run with a different random seed.

For each of the $5$ trajectories of the SDE of SHGD, we initialize each trajectory at $(x_0,y_0)=(0.7,0.7)$, use a discretization step $dt= \frac{\eta}{10} = 0.00001$ for the Euler–Maruyama method, and integrate the system for $N=1000000$ iterations. The noise used to perturb the gradients is $Z \sim \mathcal{N}(0, \sigma \mathbf{I}_{2})$ and $\sigma = 1.0$. Each trajectory is run with a different random seed.

\paragraph{SEG.} This paragraph refers to the \textit{center-right} and \textit{right} of Figure~\ref{mm:fig:SDEs}. Inspired by \textbf{Example 5.1} in \citep{hsieh2019convergence}, we use $f(x,y) := xy - \epsilon \phi(y)$ where $\phi(z):= \frac{1}{2}z^2 - \frac{1}{4}z^4$ and $\epsilon = 0.01$. For two different values of $\rho$, we show the comparison between the average of $5$ realizations of the trajectories of SEG with the average of $5$ simulations of the trajectories of the SDE of SEG. Additionally, we show the comparison with the average of $5$ simulations of the trajectories of the SDE of SGDA.

For each $ \rho \in \{0.1, 1 \}$, we repeat the following procedure: For each of the $5$ trajectories of SEG, we initialize each trajectory at $(x_0,y_0)=(1.0,1.0)$, use a stepsize $\eta=0.01$, and run the optimizer for $N=10000$ iterations. The noise used to perturb the gradients is $Z \sim \mathcal{N}(0, \sigma \mathbf{I}_{2})$ and $\sigma = 1.0$. Each trajectory is run with a different random seed.

For each $ \rho \in \{0.1, 1 \}$, we repeat the following procedure: For each of the $5$ trajectories of the SDE of SEG, we initialize each trajectory at $(x_0,y_0)=(1.0,1.0)$, use a discretization step $dt= \frac{\eta}{10} = 0.001$ for the Euler–Maruyama method, and integrate the system for $N=100000$ iterations. The noise used to perturb the gradients is $Z \sim \mathcal{N}(0,\sigma \mathbf{I}_{2})$ and $\sigma = 1.0$. Each trajectory is run with a different random seed.

For each of the $5$ trajectories of the SDE of SGDA, we initialize each trajectory at $(x_0,y_0)=(1.0,1.0)$, use a discretization step $dt= \frac{\eta}{10} = 0.001$ for the Euler–Maruyama method, and integrate the system for $N=100000$ iterations. The noise used to perturb the gradients is $Z \sim \mathcal{N}(0, \sigma \mathbf{I}_{2})$ and $\sigma = 1.0$. Each trajectory is run with a different random seed.

For the \textit{right} figure, we plot the average of the trajectories. For the \textit{bottom-right} figure, we plot the average norm of the iterates $\mathbb{E}\left[\|x_k\|^2 + \|y_k\|^2\right]$ for the SEG and $\mathbb{E}\left[\|X_{\eta k}\|^2 + \|Y_{\eta k}\|^2\right]$ for the SDEs. We did not report the average norm of the SDE of SGDA as it diverges and would spoil the informativeness of the figure.

\subsection{Schedulers Validation: Figure~\ref{mm:fig:Schedulers}}
In this subsection, we provide the details to replicate the experiments shown in Figure~\ref{mm:fig:Schedulers}. The objective is to provide empirical validation to Theorem~\ref{mm:thm:SHGD_Convergence_PIBG_NoG_Insights_NoSched}, Theorem~\ref{mm:thm:SHGD_Convergence_PIBG_NoG_Insights_Sched}, Theorem~\ref{mm:thm:SEG_Convergence_PIBG_NoG_Insights_NoSched}, and Theorem~\ref{mm:thm:SEG_Convergence_PIBG_NoG_Insights_Sched}. Consistently with the assumptions of these theorems, the landscape is that of the Bilinear Game $f(x,y) = 2 x y$.

\paragraph{SHGD.} This paragraph refers to the \textit{left} of Figure~\ref{mm:fig:Schedulers}. As we use the stepsize scheduler $\eta_t:= \frac{1}{\left( t+1\right)^{\gamma}}$, for $\gamma \in \{0, 0.5, 1.0\}$, we compare the average norm of the iterates across $5$ realizations of the trajectories of SHGD with the exact dynamics of such a quantity  prescribed in Theorem~\ref{mm:thm:SHGD_Convergence_PIBG_NoG_Insights_NoSched} and Theorem~\ref{mm:thm:SHGD_Convergence_PIBG_NoG_Insights_Sched}. For each of the $5$ trajectories of SHGD, we initialize each trajectory at $(x_0,y_0)=(0.1,0.1)$, use a stepsize $\eta=0.01$, and run the optimizer for $N=2000$ iterations. The noise used to perturb the gradients is $Z \sim \mathcal{N}(0, \sigma \mathbf{I}_{2})$ and $\sigma = 0.001$. Each trajectory is run with a different random seed.

\paragraph{SEG.} This paragraph refers to the \textit{right} of Figure~\ref{mm:fig:Schedulers}. As we use the stepsize scheduler $\eta_t:= \frac{1}{\left( t+1\right)^{\gamma}}$, for $\gamma \in \{0, 0.5, 1.0\}$, we compare the average norm of the iterates across $5$ realizations of the trajectories of SEG with the exact dynamics of such a quantity  prescribed in Theorem~\ref{mm:thm:SHGD_Convergence_PIBG_NoG_Insights_NoSched} and Theorem~\ref{mm:thm:SHGD_Convergence_PIBG_NoG_Insights_Sched}. For each of the $5$ trajectories of SEG, we initialize each trajectory at $(x_0,y_0)=(0.1,0.1)$, use a stepsize $\eta=0.01$, extra stepsize $\rho=1.0$, and run the optimizer for $N=2000$ iterations. The noise used to perturb the gradients is $Z \sim \mathcal{N}(0, \sigma \mathbf{I}_{2})$ and $\sigma = 0.001$. Each trajectory is run with a different random seed.

\subsection{Role of \texorpdfstring{$\rho$}{Lg}: \textit{Left} of  Figure~\ref{mm:fig:FBG_Comparison_Saddle}}
In this subsection, we provide the details to replicate the experiments shown on the \textit{left} of Figure~\ref{mm:fig:FBG_Comparison_Saddle}. The objective is to provide empirical validation to the insights derived in Paragraph~\ref{mm:parag:roleofrho_1} and Paragraph~\ref{mm:parag:roleofrho_2}. Consistently with the assumptions, the landscape is that of the Generalized Game $f(x,y) = \frac{3}{2}x^2 + x y - \frac{3}{2}y^2$.

Let us remember that $\rho^{\text{H}}$ is meant to replicate the speed of the exponential decay of SHGD while $\rho^{\text{V}}$ is meant to achieve the lowest possible asymptotic variance of SEG. Finally, this is a case where \textbf{negative} $\rho$ converges to the optimum faster than SGDA and than any positive $\rho$. Of course, this particular choice confirms that large (absolute) values of $\rho$ result in larger suboptimality. It is key to notice that we indeed verify all these insights clearly in this Figure.

\paragraph{SHGD.} We plot the average norm of the iterates across $5$ realizations of the trajectories of SHGD. For each of the $5$ trajectories of SHGD, we initialize each trajectory at $(x_0,y_0)=(1.0,1.0)$, use a stepsize $\eta=0.01$, and run the optimizer for $N=1000$ iterations. The noise used to perturb the gradients is $Z \sim \mathcal{N}(0, \sigma \mathbf{I}_{2})$ and $\sigma = 0.1$. Each trajectory is run with a different random seed.

\paragraph{SEG.} For different values of $\rho$, we repeat the following procedure: We plot the average norm of the iterates across $5$ realizations of the trajectories of SEG. For each of the $5$ trajectories of SEG, we initialize each trajectory at $(x_0,y_0)=(1.0,1.0)$, use a stepsize $\eta=0.01$, and run the optimizer for $N=1000$ iterations. The noise used to perturb the gradients is $Z \sim \mathcal{N}(0, \sigma \mathbf{I}_{2})$ and $\sigma = 0.1$. Each trajectory is run with a different random seed. The values of $\rho$ we used are $\rho=-5$, $\rho^{\text{H}} = \frac{a^2 + \lambda^2 - a}{\lambda^2-a^2} = - 0.875$, $\rho^{\text{V}}=\frac{1}{a + \lambda} = \frac{1}{4}$, and $\rho=0$ which corresponds to SGDA in the Figure.

\begin{figure}%
    \centering\subfloat{{\includegraphics[width=0.49\linewidth]{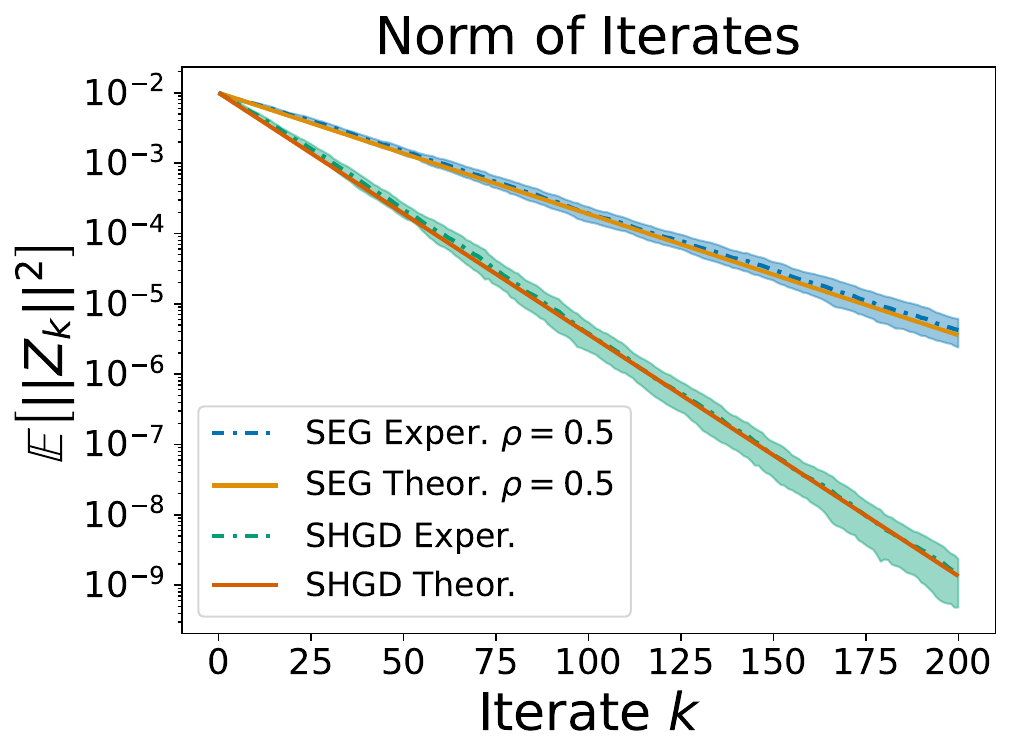} }}%
    \subfloat{{\includegraphics[width=0.49\linewidth]{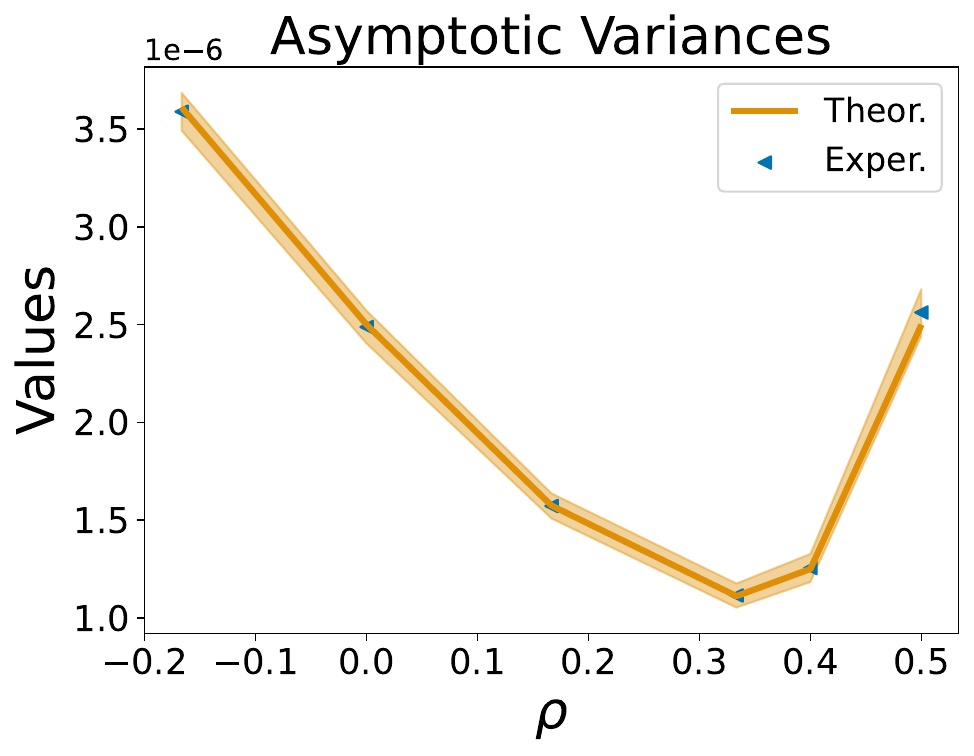} }}%
    \caption{Empirical validation: Corollary~\ref{mm:thm:SHGD_Convergence_PIBG_NoM} and Corollary~\ref{mm:thm:SEG_Convergence_PIBG_NoM} (Left) and Equation~\ref{mm:eq:varFBG_app} (Right).}%
    \label{mm:fig:VarianceAndNoM}%
\end{figure}

\subsection{Escape from \textit{Bad Saddles}: \textit{Right} of  Figure~\ref{mm:fig:FBG_Comparison_Saddle}}
In this subsection, we provide the details to replicate the experiments shown on the \textit{right} of Figure~\ref{mm:fig:FBG_Comparison_Saddle}. The objective is to provide empirical validation to the insights derived in Paragraph~\ref{mm:parag:roleofrho_1} and Paragraph~\ref{mm:parag:roleofrho_2}, with a special focus on the ability of SEG to escape \textit{bad saddles} compared to SHGD that gets trapped. Consistently with the assumptions, the landscape is that of the Generalized Game $f(x,y) = -\frac{1}{2}x^2 + 2 x y + \frac{1}{2}y^2$. We indeed observe that consistently with the theory, SHGD is attracted by such undesirable saddle points while suitable choices of $\rho$ allow SEG to escape the saddle. Interestingly, unfortunate choices of $\rho$ replicate the regrettable behavior of SHGD.

\paragraph{SHGD.} We plot the average norm of the iterates across $5$ realizations of the trajectories of SHGD. For each of the $5$ trajectories of SHGD, we initialize each trajectory at $(x_0,y_0)=(1.0,1.0)$, use a stepsize $\eta=0.001$, and run the optimizer for $N=2000$ iterations. The noise used to perturb the gradients is $Z \sim \mathcal{N}(0, \sigma \mathbf{I}_{2})$ and $\sigma = 0.1$. Each trajectory is run with a different random seed.

\paragraph{SEG.} For different values of $\rho$, we repeat the following procedure: We plot the average norm of the iterates across $5$ realizations of the trajectories of SEG. For each of the $5$ trajectories of SEG, we initialize each trajectory at $(x_0,y_0)=(1.0,1.0)$, use a stepsize $\eta=0.001$, and run the optimizer for $N=2000$ iterations. The noise used to perturb the gradients is $Z \sim \mathcal{N}(0, \sigma \mathbf{I}_{2})$ and $\sigma = 0.1$. Each trajectory is run with a different random seed. The values of $\rho$ we used are $\rho=-1$, $\rho^{\text{H}} = \frac{a^2 + \lambda^2 - a}{\lambda^2-a^2} = 2$, $\rho^{\text{V}}=\frac{1}{a + \lambda} = 1$, and $\rho=0$ which corresponds to SGDA in the Figure.

\subsection{Empirical Validation of \textit{Left} of Figure~\ref{mm:fig:VarianceAndNoM}}
In this subsection, we provide the details to replicate the experiments shown on the \textit{left} of Figure~\ref{mm:fig:VarianceAndNoM}. The objective is to provide empirical validation to Corollary~\ref{mm:thm:SHGD_Convergence_PIBG_NoM} and Corollary~\ref{mm:thm:SEG_Convergence_PIBG_NoM}. Consistently with the assumptions, the landscape is that of the Stochastic Bilinear Game $f(x,y) = x^{\top} \E_{\xi}  \left[ \mathbf{\Lambda}_{\xi} \right] y$ such that $\mathbf{\Lambda}_{\xi}$, where $\mathbf{\Lambda} = 2 \mathbf{I}_{2}$ and $\xi \sim \mathcal{N}(0, \sigma \mathbf{I}_{2})$, and $\sigma = 1.0$. We indeed observe that the average behavior of the norm of the iterates of SEG and SHGD matches that prescribed by Corollary~\ref{mm:thm:SHGD_Convergence_PIBG_NoM} and Corollary~\ref{mm:thm:SEG_Convergence_PIBG_NoM}.

\paragraph{SHGD.} We compare the average norm of the iterates across $5$ realizations of the trajectories of SHGD with the exact dynamics prescribed by Corollary~\ref{mm:thm:SHGD_Convergence_PIBG_NoM}. For each of the $5$ trajectories of SHGD, we initialize each trajectory at $(x_0,y_0)=(0.1,0.1)$, use a stepsize $\eta=0.01$, and run the optimizer for $N=200$ iterations. Each trajectory is run with a different random seed.

\paragraph{SEG.} We compare the average norm of the iterates across $5$ realizations of the trajectories of SEG with the exact dynamics prescribed by Corollary~\ref{mm:thm:SHGD_Convergence_PIBG_NoM}. For each of the $5$ trajectories of SHGD, we initialize each trajectory at $(x_0,y_0)=(0.1,0.1)$, use a stepsize $\eta=0.01$, extra stepsize $\rho=0.5$, and run the optimizer for $N=200$ iterations. Each trajectory is run with a different random seed.

\subsection{Empirical Validation of \textit{Right} of Figure~\ref{mm:fig:VarianceAndNoM}: The asymptotic variance of SEG is influenced by \texorpdfstring{$\rho$}{Lg}}
In this subsection, we provide the details to replicate the experiments shown on the \textit{right} of Figure~\ref{mm:fig:VarianceAndNoM}. The objective is to provide empirical validation to Eq.~\ref{mm:eq:varFBG_app}. Consistently with the assumptions, the landscape is that of the Generalized Game $f(x,y) = x^2 + x y - y^2$. We indeed observe that the experimental average asymptotic variance of SEG matches the one prescribed by Eq.~\ref{mm:eq:varFBG_app}.

For different values of $\rho$, we repeat the following procedure: We compare the average asymptotic variance of the iterates across $5$ realizations of the trajectories of SEG with the exact formula prescribed by Eq.~\ref{mm:eq:varFBG_app}. For each of the $5$ trajectories of SEG, we initialize each trajectory at $(x_0,y_0)=(0.01,0.01)$, use a stepsize $\eta=0.01$, and run the optimizer for $N=200000$ iterations. Each trajectory is run with a different random seed. The values of $\rho$ used are $\rho \in \left\{-\frac{1}{6}, 0, \frac{1}{6}, \frac{1}{3}, \frac{2}{5}, \frac{1}{2}\right\}$.

\chapter{Appendix for Chapter~\ref{chap:adaptive}: Adaptive Methods}
\label{app:adaptive}

\section{Additional Related Works} \label{adp:app:RelWorks}

In this section, we list some papers that derived or used SDEs to model optimizers. In particular, we focus on the aspect of empirically verifying the validity of such SDEs in the sense that they indeed track the respective optimizers. We divide these into three categories: Those that did not carry out any type of validation, those that did it on simple landscapes (quadratic functions et similia), and those that did small experiments on neural networks.

While the following works contribute to the theoretical understanding, they do not provide direct experimental validation of their SDE approximations or the derived insights: \citep{liu2018diffusion,hu2019global,bercher2020weak,zhu2020sharp,cui2020momentum,maulen2021continuous,wang2020asymptotic,lanconelli2022note,ayadi2021stochastic,soto2022sde,li2022uniform,wang2022two,bardi2022deep,chen2022approximation,kunin2023limiting,zhang2023stochastic,sun2023scheduling,li2023fast, gess2024stochastic,dambrine2024stochastic,maulen2024stochastic}.

The following ones carried out validation experiments on artificial landscapes, e.g., quadratic or quartic functions, or easy regression tasks: \citep{li2017stochastic,li2019stochastic,zhou2020stochastic,an2020stochastic,fontaine2021convergence,gu2021adversarial,su2023accelerated,ankirchner2024comparison}.

Some recent papers have performed experiments involving neural networks (see, e.g., \citep{paquette2021sgd,compagnoni2023sde}). In both works, the authors simulate the corresponding SDEs using numerical integrators and then compare the results with those of the associated optimizers. Specifically, \citep{paquette2021sgd} validates the SDE on a shallow MLP, while \citep{compagnoni2023sde} performs the validation on both a shallow and a deep MLP.

In contrast, the studies by \citep{Li2021validity,Malladi2022AdamSDE} do not empirically validate their derived SDEs through numerical integration. While their analysis of SVAG provides valuable insights, we believe there are conceptual aspects worth discussing:

\begin{enumerate}
    \item After deriving an SDE for an optimizer which we refer to as ``\textit{Optimizer A}'', one observes that simulating these SDEs can be computationally expensive;
    \item To mitigate this computational challenge, \citep{Li2021validity,Malladi2022AdamSDE} introduce a discrete-time algorithm called SVAG, which shares the same SDE as ``\textit{Optimizer A}''. Importantly, SVAG does not perform a numerical integration of the original SDE, as it does not require access to either the drift or diffusion term;
    \item \citep{Li2021validity,Malladi2022AdamSDE} simulate SVAG and observe that it tracks ``\textit{Optimizer A}'' closely, which they interpret as evidence that the SDE is a suitable approximation for ``\textit{Optimizer A}''.
\end{enumerate}

However, it is important to note that \citep{Li2021validity,Malladi2022AdamSDE} do not directly validate the SDE by simulating it. To illustrate a potential concern with this approach, consider the following hypothetical scenario:

\begin{enumerate}
    \item Derive an SDE for ``\textit{Optimizer A}'';
    \item Recognize that simulating the SDE is computationally costly;
    \item Define another discrete-time algorithm called ``\textit{Optimizer B}'', which coincides with ``\textit{Optimizer A}'' and therefore, by definition, shares the same SDE;
    \item Simulate ``\textit{Optimizer B}'' and observe that it tracks ``\textit{Optimizer A}'' perfectly, since they are identical by construction;
    \item Conclude that the SDE is a good approximation for ``\textit{Optimizer A}''.
\end{enumerate}

While the reasoning in prior work~\citep{Li2021validity,Malladi2022AdamSDE} demonstrates that SVAG is a discrete-time optimizer that shares the same SDE as ``\textit{Optimizer A}'', this alone does not establish that the SDE is the correct or most suitable model for ``\textit{Optimizer A}''. Simply comparing two algorithms that share an SDE does not necessarily confirm the validity of the SDE itself. Otherwise, an optimizer compared with itself would trivially satisfy this criterion. A more direct validation of the SDE would require numerical integration using a method that explicitly incorporates the drift and diffusion terms \citep{higham2001algorithmic,milstein2013numerical}.

\section{Theoretical Framework - Weak Approximation}\label{adp:sec:theor}

The weak-approximation machinery used in this appendix is centralized in Appendix~\ref{app:weak_approximation_framework}: the polynomial-growth $\bigO(\eta^p)$ convention is stated in Eq.~\ref{app:eq:polynomial_growth_big_o}, the one-step moment expansion for small-noise SDEs is Lemma~\ref{app:lem:small_noise_sde_moments}, and the local-to-global weak-approximation theorem is Theorem~\ref{app:thm:milstein_moment_matching}.

The sign-map regularity lemmas that are also used in Appendix~\ref{app:compression} are centralized in Section~\ref{app:shared_sign_regularities}; they are Lemmas~\ref{app:lem:smooth_density_regularities} and~\ref{app:lem:sqrt_derivative_bounds}.  The rest of this appendix contains only assumptions and optimizer-specific derivations.

\subsection{Assumptions}\label{adp:sec:AllAss}

The optimizer-specific assumptions used below are sufficient to apply the weak-approximation theorem and to guarantee the regularity of the SDE coefficients.  They are also deliberately aligned with, or weaker than, assumptions commonly used in the SDE literature on stochastic optimization.

\paragraph{SignSGD.}
For SignSGD, we use three assumptions on the gradient noise.  First, for every $x$, the noise $Z(x)$ admits a strictly positive density $g_x$ and the map $(x,y)\mapsto g_x(y)$ belongs to $C^8(\mathbb{R}^n\times\mathbb{R}^n)$, with all partial derivatives up to order $8$ integrable in $y$ and uniformly bounded in $x$ in $L^1$.  This condition includes the Gaussian case and also covers Student's $t$ examples used in the heavy-tailed analysis.  It is therefore more general than the Gaussian-noise assumption often adopted in SDE models of stochastic optimization; see, among others, \citep{ahn2012bayesian,chen2014stochastic,mandt2016variational,mandt2017stochastic,zhu2019anisotropic,wu2020noisy,Xie2021}, and the heuristic justification in \citep{jastrzkebski2017three}.
Second, for every compact set $K$ we assume
\[
    \sup_{x\in K}|g(x,\cdot)|\in L^1(\mathbb{R}^n),
\]
which is again satisfied in the Gaussian setting.  Third, the functions $l_m(x)$ appearing in Eq.~\eqref{app:eq:sqrt_derivative_lm} are assumed to have polynomial growth.  This is the condition needed below to ensure that the covariance square-root coefficients of the SignSGD SDE and their derivatives belong to the polynomial-growth class $G$.

\paragraph{Adam(W) and RMSprop(W).}
For Adam(W) and RMSprop(W), we assume, consistently with \citet{Malladi2022AdamSDE}, that $\sqrt{\Sigma}(x)$ belongs to $G$ together with its derivatives, is Lipschitz, is bounded, and satisfies affine growth.  We also assume that $(\nabla f(x))^2$ is Lipschitz and has affine growth.  This follows, for instance, from bounded-gradient assumptions commonly used in convergence analyses of RMSprop and Adam; see \citep{luo2018adaptive, defossez2020simple,guo2021novel,huang2021super} and the discussion in Section~2.1 of \citet{shi2021rmsprop}.

\paragraph{Remark.}
The assumptions above are sufficient technical conditions for the weak-approximation arguments used in this appendix.  In line with Remark~11 of \citet{li2019stochastic}, some global conditions can be weakened by localization or by modifying the loss outside the region of interest when the gradients point inward for sufficiently large $x$.

Regarding the drift and diffusion coefficients, several papers using this framework do not explicitly verify the required regularity before applying weak-approximation theorems \citep{hu2019global,an2020stochastic,zhu2020sharp,cui2020momentum,maulen2021continuous,wang2022two,compagnoni2023sde,compagnoni2024sde,li2017stochastic}.  Even in \citet{li2019stochastic}, the proof effectively works on compact sets in order to use mollification and regularity arguments.  We therefore state the coefficient assumptions explicitly and use the shared regularity lemmas in Section~\ref{app:shared_sign_regularities} whenever the sign map is involved.

\subsection{Formal derivation - SignSGD} \label{adp:sec:formal_SignSGD}

In this subsection, we provide the first formal derivation of an SDE model for SignSGD. Let us consider the stochastic process $ X_t \in \mathbb{R}^{d} $ defined as the solution of
\begin{equation}\label{adp:eq:SignSGD_SDE}
d X_t = - (1 - 2 \mathbb{P}(\nabla f_{\gamma}(X_{t})<0)) dt + \sqrt{\eta} \sqrt{\bar\Sigma (X_t)} d W_t,
\end{equation}
where
\begin{align} \label{adp:eq:SignSGD_sigma_star}
 \bar\Sigma(x) = \E[\xi_{\gamma}(x)\xi_{\gamma}(x)^\top],
\end{align}
and $\xi_{\gamma}(x):= \sign (\nabla f_{\gamma}(x)) - 1 + 2 \mathbb{P}(\nabla f_{\gamma}(x)<0)$ the noise in the sample $ \sign \left(\nabla f_{\gamma}(x) \right)$. The following theorem guarantees that such a process is a $1$-order SDE of the discrete-time algorithm of SignSGD
\begin{equation}\label{adp:eq:SignSGD_Discr_Update_app}
    x_{k+1} = x_k - \eta \sign \left(\nabla f_{\gamma_k }(x_k) \right),
\end{equation}
with $ x_0 \in \mathbb{R}^d$, $\eta \in \R^{>0}$ is the stepsize, the mini-batches $\{ \gamma_k \}$ are modeled as i.i.d.~random variables uniformly distributed on $\{ 1, \cdots, N \}$, and of size $B\geq 1$.

Before proceeding, we ensure that the SDE admits a unique solution and that its coefficients are sufficiently regular.

\begin{lemma}
    The drift term $b(x):= - \left( 1 - 2 \mathbb{P}(\nabla f_{\gamma}(x) < 0) \right)$ is Lipschitz, satisfies affine growth, and belongs to the space $G$ together with its derivatives.
\end{lemma}

\begin{proof}
    Since we are assuming that the gradient noise has a smooth and bounded probability density function,\footnote{This is commonly assumed in the literature. Among others, \citet{ahn2012bayesian,chen2014stochastic,mandt2016variational,mandt2017stochastic,zhu2019anisotropic,wu2020noisy,Xie2021} assume that it is Gaussian, while \citet{jastrzkebski2017three} offers an intuitive justification.} the drift can be rewritten in terms of the CDF $F_{Z}(x)$ of the noise as $b(x):= 2 F_{Z}(-\nabla f(x))-1$, whose derivative is $-2 F^{'}_{Z}(-\nabla f(x))\nabla^2 f(x)$. Since the density function and the Hessian of $f$ are bounded, we conclude that the derivative is bounded. Therefore, the drift is Lipschitz and as regular as $\nabla f$, meaning that each entry is in $G$, together with its derivatives. Finally, since it is bounded, it has affine growth.
\end{proof}

\begin{lemma}
    The diffusion coefficient $\sqrt{\overline{\Sigma}}$ satisfies the affine growth condition.
\end{lemma}

\begin{proof}
    Since it is bounded, the result follows immediately.
\end{proof}

\begin{lemma}
\label{adp:CorollaryNoise}
Let us assume the same assumptions as Lemma~\ref{app:lem:smooth_density_regularities}. Additionally, assume that
\[
\sup_{x \in K}\left\vert g(x,\cdot) \right\vert \in L^1(\mathbb{R}^n)
\]
for all compact sets $K$. Then the entries of $\overline{\Sigma}$ in Eq.~\ref{adp:eq:SignSGD_sigma_star} are in $C_b^7(\mathbb{R}^n)$.
\end{lemma}

\begin{proof}
    By the definition of $\overline{\Sigma}$ in terms of the $\text{sign}$-function and dominated convergence, from the additional assumption on $g$, it follows that $\overline{\Sigma}$ is continuous. So Lemma~\ref{app:lem:smooth_density_regularities} entails that the entries of $\overline{\Sigma}$ are in $C_b^7(\mathbb{R}^n)$.
\end{proof}

\begin{lemma}
    Under the assumption that
    \begin{equation}\label{adp:PositiveDensity}
    g(x,y) > 0,
    \end{equation}
    the covariance matrix $\overline{\Sigma}$ is positive definite.
\end{lemma}

\begin{proof}
    For $y = (y_1, \dots, y_n)^T$, observe that
    \[
    \left( \overline{\Sigma}(x) y, y \right) = \sum_{i,j=1}^{n} y_i \mathbb{E} \left[ \xi_{\gamma}^i(x) \xi_{\gamma}^j(x) \right] y_j = \mathbb{E} \left[ \left( \sum_{i=1}^{n} \xi_{\gamma}^i(x) y_i \right)^2 \right].
    \]
    Using the definition of $\xi_{\gamma}$ and the positivity of the density $g$, we can argue by contradiction and see that for $y \neq 0$, the right-hand side of the equation must be strictly greater than zero for all $x$. Therefore, $\overline{\Sigma}(x) \in \mathbb{S}$ for all $x$, where $\mathbb{S}$ denotes the open set of positive definite matrices in the space of symmetric $n \times n$ matrices.
\end{proof}

\begin{corollary}
    Since $\overline{\Sigma}$ is positive definite and its entries are in $C_b^7(\mathbb{R}^n)$, $\sqrt{\overline{\Sigma}}$ is Lipschitz.
\end{corollary}

\begin{proof}
    The function
    \[
    \varphi: \mathbb{S} \to \mathbb{S}, \quad A \mapsto \sqrt{A}
    \]
    has Fréchet derivatives of any order on $\mathbb{S}$ \citep[see, e.g.,][]{MN}. Therefore, $\overline{\Sigma}^{1/2} \in C^7(\mathbb{R}^n)$, and since $\overline{\Sigma} \in C_b^7(\mathbb{R}^n)$, $\overline{\Sigma}^{1/2}$ is Lipschitz continuous \citep[Proposition~6.2]{IW}.
\end{proof}

\begin{proposition}
\label{adp:Prop}
Assume the conditions of Lemma~\ref{app:lem:sqrt_derivative_bounds} and assume that the functions $l_m(x)$ for $m=1, \dots, 7$ in Eq.~\eqref{app:eq:sqrt_derivative_lm} are of polynomial growth. Then $\overline{\Sigma}^{1/2} \in G$ together with its derivatives.
\end{proposition}

\begin{corollary}
    If the noise $Z(x) \sim \mathcal{N}(0,\Sigma)$ or $Z(x) \sim t_{\nu}(0,\Sigma)$, then $\overline{\Sigma}^{1/2} \in G$ together with its derivatives.
\end{corollary}
\begin{proof}
With the definition of $\Xi(x)$ given in Lemma~\ref{adp:lemma:SignSGD_SDE_Simplified_WildNoise}, the function $K(x) := \sqrt{1- 4\Xi(x)^2}$ is in $G$ together with its derivative: It is easy to verify that all the derivatives of $K(x)$ are bounded even in the case $\nu=1$, which is the most pathological one. Therefore, $\sqrt{\overline{\Sigma}}(x)$ is in $G$ together with its derivatives.
\end{proof}

\begin{remark}\label{adp:remark:SignSGD}
    Based on the above results, we have that under mild assumptions on the noise structures (see Section~\ref{adp:sec:AllAss}) that cover and generalize the well-accepted Gaussianity, e.g., covering Student's t as well, the SDE of SignSGD admits a unique solution and its coefficients are regular enough to apply Lemma~\ref{app:lem:small_noise_sde_moments} and Theorem~\ref{app:thm:milstein_moment_matching}.
\end{remark}

\begin{mybox}{gray}
\begin{theorem}[Stochastic modified equations] \label{adp:thm:SignSGD_SDE}
Let $0<\eta<1, T>0$ and set $N=\lfloor T / \eta\rfloor$. Let $ x_k \in \mathbb{R}^{d}, 0 \leq k \leq N$ denote a sequence of SignSGD iterations defined by Eq.~\ref{adp:eq:SignSGD_Discr_Update_app}. Consider the stochastic process $X_t$ defined in Eq.~\ref{adp:eq:SignSGD_SDE} and fix some test function $g \in G$ and suppose that $g$ and its partial derivatives up to order 6 belong to $G$.

Then, under Assumption~\ref{app:ass:regularity_f}, there exists a constant $ C>0 $ independent of $ \eta $ such that for all $ k=0,1, \ldots, N $, we have

$$
\left|\E g\left(X_{k \eta}\right)-\E g\left(x_k\right)\right| \leq C \eta .
$$

That is, the SDE~\ref{adp:eq:SignSGD_SDE} is an order $ 1 $ weak approximation of the SignSGD iterations~\ref{adp:eq:SignSGD_Discr_Update_app}.
\end{theorem}
\end{mybox}

\begin{mybox}{gray}
\begin{lemma} \label{adp:lemma:SignSGD_SDE}
Under the assumptions of Theorem~\ref{adp:thm:SignSGD_SDE}, let $ 0<\eta<1 $ and consider $ x_k, k \geq 0 $ satisfying the SignSGD iterations
$$
x_{k+1} = x_k - \eta \sign \left( \nabla f_{\gamma_k }(x_k) \right)
$$
with $ x_0 \in \mathbb{R}^d $. From the definition the one-step difference $ \bar{\Delta}=x_1-x $, then we have

\begin{enumerate}
\item $ \E \bar{\Delta}_{i}= - \left( 1- 2 \mathbb{P} \left( \partial_{i} f_{\gamma} < 0 \right) \right) \eta \quad \forall i = 1, \ldots, d$;
\item $ \E \bar{\Delta}_{i} \bar{\Delta}_{j}= \left( \left( 1- 2 \mathbb{P} \left( \partial_{i} f_{\gamma} < 0 \right) \right)\left( 1- 2 \mathbb{P} \left( \partial_{j} f_{\gamma} < 0 \right) \right) + \bar \Sigma_{(i j)} \right) \eta^2 \quad \forall i,j = 1, \ldots, d$;
\item $\E \prod_{j=1}^s \Bar{\Delta}_{i_j} =\mathcal{O}\left(\eta^3\right) \quad \forall s \geq 3, \quad i_j \in \{ 1, \ldots, d\}$.
\end{enumerate}
All the functions above are evaluated at $ x $.
\end{lemma}
\end{mybox}

\begin{proof}[Proof of Lemma~\ref{adp:lemma:SignSGD_SDE}]

First of all, we have that by definition

\begin{equation}
    \E \left[ x^i_1- x^i \right] = - \eta \E \left[\sign \left( \partial_{i} f_{\gamma}(x) \right)   \right],
\end{equation}
which implies
\begin{equation}
    \E \bar{\Delta}_{i}=- \left( 1- 2 \mathbb{P} \left( \partial_{i} f_{\gamma}(x) < 0 \right) \right) \eta \quad \forall i = 1, \ldots, d.
\end{equation}

Second, we have that by definition

\begin{align}
    \E \left[ \left(x_1- x\right)\left(x_1- x\right)^\top \right] = & \E \left[ \left(x_1- x\right)\right]\E \left[\left(x_1- x\right)^\top \right] + \\
    & \E \Big [ \left(\sign \left( \nabla f_{\gamma}(x) \right)- 1 + 2 \mathbb{P} \left( \nabla f_{\gamma}(x) < 0 \right) \right)  \\
    & \left(\sign \left( \nabla f_{\gamma}(x)  \right)- 1 + 2 \mathbb{P} \left( \nabla f_{\gamma}(x) < 0 \right) \right)^\top \Big] \eta^2,
\end{align}
which implies that

\begin{equation}
    \E \bar{\Delta}_{i} \bar{\Delta}_{j}= \left( 1- 2 \mathbb{P} \left( \partial_{i} f_{\gamma} < 0 \right) \right)\left( 1- 2 \mathbb{P} \left( \partial_{j} f_{\gamma} < 0 \right) \right) \eta^2 + \bar \Sigma_{(i j)} \eta^2 \quad \forall i,j = 1, \ldots, d.
\end{equation}
Finally, by definition

\begin{equation}
    \E \prod_{j=1}^s \Bar{\Delta}_{i_j} =\mathcal{O}\left(\eta^3\right) \quad \forall s \geq 3, \quad i_j \in \{ 1, \ldots, d\},
\end{equation}
which concludes our proof.
\end{proof}

\begin{proof}[Proof of Theorem~\ref{adp:thm:SignSGD_SDE}] 
\label{adp:proof:SignSGD_SDE}
To prove this result, all we need to do is check the conditions in Theorem~\ref{app:thm:milstein_moment_matching}. As we apply Lemma~\ref{app:lem:small_noise_sde_moments}, we make the following choices:

\begin{itemize}
\item $b(x)= - (1 - 2 \mathbb{P}\left(\nabla f_{\gamma}(x)<0\right))$;
\item $\sigma(x) = \sqrt{\bar \Sigma(x)}$.
\end{itemize}
First of all, we notice that $\forall i = 1, \ldots, d$, it holds that

\begin{itemize}
\item $\E \bar{\Delta}_{i} \overset{\text{1. Lemma~\ref{adp:lemma:SignSGD_SDE}}}{=} - \left( 1- 2 \mathbb{P} \left( \partial_{i} f_{\gamma}(x) < 0 \right) \right) \eta $;
\item $ \E \Delta_{i} \overset{\text{1. Lemma~\ref{app:lem:small_noise_sde_moments}}}{=} - \left( 1- 2 \mathbb{P} \left( \partial_{i} f_{\gamma}(x) < 0 \right) \right) \eta  +\mathcal{O}\left(\eta^2\right)$.
\end{itemize}
Therefore, we have that for some $K_1(x) \in G$,
\begin{equation}\label{adp:eq:SignSGD_cond1}
\left|\E \Delta_{i}-\E \bar{\Delta}_{i}\right| \leq K_1(x) \eta^{2}, \quad \forall i = 1, \ldots, d.
\end{equation}
Additionally, we notice that $\forall i,j = 1, \ldots, d$, it holds that

\begin{itemize}
\item $ \E \bar{\Delta}_{i} \bar{\Delta}_{j} \overset{\text{2. Lemma~\ref{adp:lemma:SignSGD_SDE}}}{=}\left( 1- 2 \mathbb{P} \left( \partial_{i} f_{\gamma}(x) < 0 \right) \right)\left( 1- 2 \mathbb{P} \left( \partial_{j} f_{\gamma}(x) < 0 \right) \right) \eta^2 + \bar \Sigma_{(i j)}(x) \eta^2$;
\item $ \E \Delta_{i} \Delta_{j} \overset{\text{2. Lemma~\ref{app:lem:small_noise_sde_moments}}}{=} \left( \left( 1- 2 \mathbb{P} \left( \partial_{i} f_{\gamma}(x) < 0 \right) \right)\left( 1- 2 \mathbb{P} \left( \partial_{j} f_{\gamma}(x) < 0 \right) \right) + \bar \Sigma_{(i j)}(x) \right) \eta^2 + \mathcal{O}\left(\eta^3 \right)$.
\end{itemize}
Therefore, we have that for some $K_2(x) \in G$,
\begin{equation}\label{adp:eq:SignSGD_cond2}
\left|\E \Delta_{i} \Delta_{j} - \E \bar{\Delta}_{i} \bar{\Delta}_{j}\right| \leq K_2(x) \eta^{2}, \quad \forall i,j = 1, \ldots, d.
\end{equation}
Additionally, we notice that $\forall s \geq 3, \forall i_j \in \{1, \ldots, d \}$, it holds that

\begin{itemize}
\item $ \E \prod_{j=1}^s \bar{\Delta}_{i_j}\overset{\text{3. Lemma~\ref{adp:lemma:SignSGD_SDE}}}{=}\mathcal{O}\left(\eta^3\right)$;
\item $ \E \prod_{j=1}^s \Delta_{i_j}\overset{\text{3. Lemma~\ref{app:lem:small_noise_sde_moments}}}{=}\mathcal{O}\left(\eta^3\right)$.
\end{itemize}
Therefore, we have that for some $K_3(x) \in G$,
\begin{equation}\label{adp:eq:SignSGD_cond3}
\left|\E \prod_{j=1}^s \Delta_{i_j}-\E \prod_{j=1}^s \bar{\Delta}_{i_j}\right| \leq K_3(x) \eta^{2}.
\end{equation}
Additionally, for some $K_4(x) \in G$, $\forall i_j \in \{1, \ldots, d \}$,
\begin{equation} \label{adp:eq:SignSGD_cond4}
\E \prod_{j=1}^{ 3}\left|\bar{\Delta}_{\left(i_j\right)}\right| \overset{\text{3. Lemma~\ref{adp:lemma:SignSGD_SDE}}}{\leq}K_4(x) \eta^{2}.
\end{equation}
\begin{remark}
    Remembering Remark~\ref{adp:remark:SignSGD}, and  thanks to Eq.~\ref{adp:eq:SignSGD_cond1}, Eq.~\ref{adp:eq:SignSGD_cond2}, Eq.~\ref{adp:eq:SignSGD_cond3}, and Eq.~\ref{adp:eq:SignSGD_cond4}, the claim follows from Lemma~\ref{app:lem:small_noise_sde_moments} and Theorem~\ref{app:thm:milstein_moment_matching}.
\end{remark}
\end{proof}

In all the following results, the reader will notice that all the drifts, diffusion terms, and noise assumptions are selected to guarantee that the SDE we derived for SignSGD is indeed a $1$ weak approximation for SignSGD even without the mollification argument used by \citet{li2019stochastic} to handle the regularity issues.

\begin{mybox}{gray}
\begin{corollary}\label{adp:thm:SignSGD_SDE_Simplified}
Let us take the same assumptions as Theorem~\ref{adp:thm:SignSGD_SDE}, and that the stochastic gradient is $\nabla f_{\gamma}(x) = \nabla f(x) + Z$ such that $Z \sim \mathcal{N}(0, \Sigma) $ that does not depend on $x$. Then, the following SDE provides a $1$ weak approximation of the discrete update of SignSGD
\begin{align}\label{adp:eq:SignSGD_SDE_Simplified}
d X_t = - \erf \left( \frac{\Sigma^{-\frac{1}{2}} \nabla f(X_t)}{\sqrt{2}} \right) dt + \sqrt{\eta} \sqrt{I_d -\diag \left( \erf \left(\frac{\Sigma^{-\frac{1}{2}} \nabla f(X_t)}{\sqrt{2}} \right) \right)^2} d W_t,
\end{align}
where the error function $\erf(x)$ and the square is applied component-wise, and $\Sigma = \diag \left( \sigma_1^2, \cdots, \sigma_d^2 \right)$.
\end{corollary}
\end{mybox}

\begin{proof}[Proof of Corollary~\ref{adp:thm:SignSGD_SDE_Simplified}]
First of all, we observe that
\begin{align}
    & 1 - 2 \mathbb{P}\left(\nabla f_{\gamma}(x)<0\right) = 1 - 2 \mathbb{P}\left(\nabla f(x) + \Sigma^{\frac{1}{2}} Z <0\right) = 1 - 2 \Phi\left( -\Sigma^{-\frac{1}{2}} \nabla f(x) \right),
\end{align}
where $\Phi$ is the cumulative distribution function of the standardized normal distribution. Remembering that
\begin{equation}
    \Phi(x) = \frac{1}{2} \left( 1 + \erf \left( \frac{x}{\sqrt{2}} \right) \right),
\end{equation}
we have that
\begin{equation}
    1 - 2 \mathbb{P}\left(\nabla f_{\gamma}(x)<0\right) = 1 - 2\frac{1}{2} \left( 1 + \erf \left( - \frac{\Sigma^{-\frac{1}{2}} \nabla f(x)}{\sqrt{2}} \right)\right) = \erf \left( \frac{\Sigma^{-\frac{1}{2}} \nabla f(x)}{\sqrt{2}} \right).
\end{equation}
Similarly, one can prove that $\bar \Sigma$ defined in~\ref{adp:eq:SignSGD_sigma_star} becomes
\begin{equation}
    \bar \Sigma = I_d -\diag \left( \erf \left(\frac{\Sigma^{-\frac{1}{2}} \nabla f(X_t)}{\sqrt{2}} \right) \right)^2.
\end{equation}
\end{proof}

\begin{mybox}{gray}
\begin{corollary}\label{adp:thm:SignSGD_SDE_Simplified_WildNoise}
Let us take the same assumptions as Theorem~\ref{adp:thm:SignSGD_SDE}, and that the stochastic gradient is $\nabla f_{\gamma}(x) = \nabla f(x) +  \sqrt{\Sigma} Z$ such that $Z \sim t_{\nu}(0, I_d) $ that does not depend on $x$ and $\nu$ is a positive integer number. Then, the following SDE provides a $1$ weak approximation of the discrete update of SignSGD
\begin{align}\label{adp:eq:SignSGD_SDE_Simplified_WildNoise}
d X_t = - 2 \Xi \left( \Sigma^{-\frac{1}{2}} \nabla f(X_t) \right) dt + \sqrt{\eta} \sqrt{I_d - 4\diag \left( \Xi \left( \Sigma^{-\frac{1}{2}} \nabla f(X_t) \right) \right)^2} d W_t,
\end{align}
where $\Xi(x)$ is defined as
\begin{equation}
    \Xi(x) := x \frac{\Gamma\left(\frac{\nu+1}{2}\right)}{\sqrt{\pi \nu} \Gamma\left(\frac{\nu}{2}\right)}{ }_2 F_1\left(\frac{1}{2}, \frac{\nu+1}{2} ; \frac{3}{2} ;-\frac{x^2}{\nu}\right),
\end{equation}
and ${ }_2 F_1\left(a, b;c; x\right)$ is the hypergeometric function. Above, function $\Xi(x)$ and the square is applied component-wise, and $\Sigma = \diag \left( \sigma_1^2, \cdots, \sigma_d^2 \right)$.
\end{corollary}
\end{mybox}

\begin{proof}
First of all, we observe that
\begin{align}
    & 1 - 2 \mathbb{P}\left(\nabla f_{\gamma}(x)<0\right) = 1 - 2 \mathbb{P}\left(\nabla f(x) + \Sigma^{\frac{1}{2}} Z <0\right) = 1 - 2 F_{\nu} \left(-\Sigma^{-\frac{1}{2}} \nabla f(x) \right),
\end{align}
where $F_{\nu} \left( x \right)$ is the cumulative function of a $t$ distribution with $\nu$ degrees of freedom. Remembering that
\begin{equation}
    F_{\nu} \left( x \right) = \frac{1}{2}  + \Xi_{\nu}(x),
\end{equation}
we have that
\begin{equation}
    1 - 2 \mathbb{P}\left(\nabla f_{\gamma}(x)<0\right) = 1 - 2 \left(\frac{1}{2} + \Xi_{\nu}(-\Sigma^{-\frac{1}{2}} \nabla f(x)) \right) = 2 \Xi_{\nu}(\Sigma^{-\frac{1}{2}} \nabla f(x)).
\end{equation}
Similarly, one can prove that $\overline{\Sigma}$ becomes
\begin{equation}
    \bar \Sigma = I_d - 4\diag \left( \Xi_{\nu} \left( \Sigma^{-\frac{1}{2}} \nabla f(X_t) \right) \right)^2.
\end{equation}
\end{proof}

\begin{lemma} \label{adp:lemma:three_phases}
Under the assumptions of Corollary~\ref{adp:thm:SignSGD_SDE_Simplified} and signal-to-noise ratio $Y_t := \frac{\Sigma^{-\frac{1}{2}} \nabla f(X_t)}{\sqrt{2}}$. Let $m$ and $q_1$ are the slope and intercept of the line secant to the graph of $\erf(x)$ between the points $(1,\erf(1))$ and $\left(\frac{3}{2},\erf\left(\frac{3}{2}\right)\right)$, while $q_2$ is the intercept of the line tangent to the graph of $\erf(x)$ and slope $m$, $ (\mathbf{q}^{+})_i := \begin{dcases}
        q_2  & \text{if $\partial_i f(x)>0$ } \\
        -q_1 & \text{if $\partial_i f(x)<0$ }
        \end{dcases}$, $(\mathbf{q}^{-})_i := \begin{dcases}
        q_1  & \text{if $\partial_i f(x)>0$ } \\
        -q_2 & \text{if $\partial_i f(x)<0$ }
        \end{dcases}$, and $\hat{q}:= \max(q_1,q_2)$. Then, the dynamics of SignSGD exhibits three \textbf{phases}:
    \begin{enumerate} 
        \item \textbf{Phase 1:} If $ \left\vert Y_t  \right\vert>\frac{3}{2}$, the SDE coincides with the ODE of SignGD:
        \begin{equation} \label{adp:sde:signsgd_ph1}
            d X_t = - \sign ( \nabla f(X_t)) dt;
        \end{equation}
        \item \textbf{Phase 2:}  If $ 1 < \left\vert Y_t \right\vert< \frac{3}{2}$:
        \begin{enumerate}
            \item $ m Y_t + \mathbf{q}^{-} \leq \frac{d \E \left[ X_t \right]}{dt}  \leq m Y_t + \mathbf{q}^{+}$;
            \item $\mathbb{P}\left[ \lVert X_t - \E \left[ X_t \right] \rVert^2_2 > a \right] \leq \frac{\eta}{a} \left( d - \lVert  m Y_t + \mathbf{q}^{-} \rVert^2_2\right)$;
        \end{enumerate}
        \item \textbf{Phase 3:} If $ \left\vert Y_t \right\vert<1$, the SDE is
        \begin{equation} \label{adp:sde:signsgd_ph3}
            d X_t = - \sqrt{\frac{2}{\pi}} \Sigma^{-\frac{1}{2}} \nabla f(X_t) dt + \sqrt{\eta} \sqrt{I_d - \frac{2}{\pi}\diag \left(\Sigma^{-\frac{1}{2}} \nabla f(X_t) \right)^2} d W_t.
        \end{equation}
    \end{enumerate}
\end{lemma}
\begin{proof}[Proof of Lemma~\ref{adp:lemma:three_phases}] Exploiting the regularity of the $\erf$ function, we approximate the SDE in Eq.~\ref{adp:eq:SignSGD_SDE_Simplified} in three different regions:
\begin{enumerate}
    \item \textbf{Phase 1:} If $ \left\vert x \right\vert>\frac{3}{2}$, $\erf (x) \sim \sign(x)$. Therefore, if $ \left\vert \frac{\Sigma^{-\frac{1}{2}} \nabla f(X_t)}{\sqrt{2}} \right\vert>\frac{3}{2}$,
    \begin{enumerate}
        \item $\erf \left( \frac{\Sigma^{-\frac{1}{2}} \nabla f(X_t)}{\sqrt{2}} \right) \sim \sign \left( \frac{\Sigma^{-\frac{1}{2}} \nabla f(X_t)}{\sqrt{2}} \right) = \sign \left( \nabla f(X_t)\right) $;
        \item $\erf \left( \frac{\Sigma^{-\frac{1}{2}} \nabla f(X_t)}{\sqrt{2}} \right)^2 \sim \sign \left( \frac{\Sigma^{-\frac{1}{2}} \nabla f(X_t)}{\sqrt{2}} \right)^2 = (1, \dots, 1) $.
    \end{enumerate}
    Therefore,
    \begin{align}
        d X_t & = - \erf \left( \frac{\Sigma^{-\frac{1}{2}} \nabla f(X_t)}{\sqrt{2}} \right) dt + \sqrt{\eta} \sqrt{I_d -\diag \left( \erf \left(\frac{\Sigma^{-\frac{1}{2}} \nabla f(X_t)}{\sqrt{2}} \right) \right)^2} d W_t \nonumber \\ 
        & \sim - \sign ( \nabla f(X_t));
    \end{align}
    \item \textbf{Phase 2:} Let $m$ and $q_1$ are the slope and intercept of the line secant to the graph of $\erf(x)$ between the points $(1,\erf(1))$ and $\left(\frac{3}{2},\erf\left(\frac{3}{2}\right)\right)$, while $q_2$ is the intercept of the line tangent to the graph of $\erf(x)$ and slope $m$. If $ 1 <  x < \frac{3}{2}$, we have that
    \begin{equation}
        m x + q_1 < \erf (x) < m x + q_2.
    \end{equation}
    Analogously, if $ -\frac{3}{2} <  x < -1$
    \begin{equation}
        m x - q_2 < \erf (x) < m x - q_1.
    \end{equation}
    Therefore, we have that if $ 1 < \left\vert \frac{\Sigma^{-\frac{1}{2}} \nabla f(X_t)}{\sqrt{2}} \right\vert < \frac{3}{2}$, then
    \begin{enumerate}
        \item \begin{equation}
        \frac{m}{\sqrt{2}} \Sigma^{-\frac{1}{2}} \nabla f(X_t) + \mathbf{q}^{-} < \erf \left( \frac{\Sigma^{-\frac{1}{2}} \nabla f(X_t)}{\sqrt{2}} \right) < \frac{m}{\sqrt{2}} \Sigma^{-\frac{1}{2}} \nabla f(X_t) + \mathbf{q}^{+},
    \end{equation}
    where
    \begin{equation}
        (\mathbf{q}^{+})_i := \begin{dcases}
        q_2  & \text{if $\partial_i f(x)>0$ } \\
        -q_1 & \text{if $\partial_i f(x)<0$ },
        \end{dcases}
    \end{equation}
    and
    \begin{equation}
        (\mathbf{q}^{-})_i := \begin{dcases}
        q_1  & \text{if $\partial_i f(x)>0$ } \\
        -q_2 & \text{if $\partial_i f(x)<0$ },
        \end{dcases}
    \end{equation}
    Therefore,
    \begin{equation}
                -\frac{m}{\sqrt{2}} \Sigma^{-\frac{1}{2}} \nabla f(X_t) - \mathbf{q}^{+} \leq \frac{d \E \left[ X_t \right]}{dt}  \leq -\frac{m}{\sqrt{2}} \Sigma^{-\frac{1}{2}} \nabla f(X_t) - \mathbf{q}^{-};
            \end{equation}
    \item Similar to the above,
    \begin{equation*}
        \left(  \frac{m}{\sqrt{2}} \Sigma^{-\frac{1}{2}} \nabla f(X_t) + \mathbf{q^{-}} \right)^2 \leq \erf \left( \frac{\Sigma^{-\frac{1}{2}} \nabla f(X_t)}{\sqrt{2}} \right)^2 \leq \left(  \frac{m}{\sqrt{2}} \Sigma^{-\frac{1}{2}} \nabla f(X_t) + \mathbf{q^{+}} \right)^2.
    \end{equation*}
    Therefore,
    \begin{align}
        \mathbb{P}\left[ \lVert X_t - \E \left[ X_t \right] \rVert^2_2 > a \right] & \leq \mathbb{P}\left[ \exists i \text{ s.t. }\vert X^i_t - \E \left[ X^i_t \right] \vert^2 > a \right] \\
        & \leq \sum_i \mathbb{P}\left[\vert X^i_t - \E \left[ X^i_t \right] \vert > \sqrt{a} \right] \nonumber \\
        &  \leq \frac{\eta}{a} \sum_i \left( 1 - \erf\left(\frac{\Sigma_i^{-\frac{1}{2}} \partial_i f(X_t)}{\sqrt{2}} \right) ^2\right) \\
        & < \frac{\eta}{a} \left( d - \lVert  \frac{m}{\sqrt{2}} \Sigma^{-\frac{1}{2}} \nabla f(X_t) + \mathbf{q}^{-} \rVert^2_2\right).
    \end{align}
    
    \end{enumerate}
    \item  \textbf{Phase 3:} If $ \left\vert x \right\vert<1$, $\erf (x) \sim \frac{2}{\sqrt{\pi}}x$. Therefore, if $ \left\vert \frac{\Sigma^{-\frac{1}{2}} \nabla f(X_t)}{\sqrt{2}} \right\vert<1$,
    \begin{enumerate}
        \item $\erf \left( \frac{\Sigma^{-\frac{1}{2}} \nabla f(X_t)}{\sqrt{2}} \right) \sim \sqrt{\frac{2}{\pi}} \Sigma^{-\frac{1}{2}} \nabla f(X_t) $;
        \item $ \left(\erf \left( \frac{\Sigma^{-\frac{1}{2}} \nabla f(X_t)}{\sqrt{2}} \right) \right) ^2 \sim \frac{2}{\pi} \left( \Sigma^{-\frac{1}{2}} \nabla f(X_t) \right)^2$.
    \end{enumerate}
    Therefore,
    \begin{align}
        d X_t & = - \erf \left( \frac{\Sigma^{-\frac{1}{2}} \nabla f(X_t)}{\sqrt{2}} \right) dt + \sqrt{\eta} \sqrt{I_d -\diag \left( \erf \left(\frac{\Sigma^{-\frac{1}{2}} \nabla f(X_t)}{\sqrt{2}} \right) \right)^2} d W_t \nonumber \\ 
        & \sim - \sqrt{\frac{2}{\pi}} \Sigma^{-\frac{1}{2}} \nabla f(X_t) dt + \sqrt{\eta} \sqrt{I_d - \frac{2}{\pi}\diag \left(\Sigma^{-\frac{1}{2}} \nabla f(X_t) \right)^2} d W_t.
    \end{align}
\end{enumerate}
\end{proof}

\begin{lemma}[Dynamics of Expected Loss]\label{adp:lemma:SignSGD_dynam_loss}
Let $f$ be $\mu$-strongly convex, $Tr(\nabla^2 f(x)) \leq \mathcal{L}_{\tau}$, and $S_t:=f(X_t) - f(X_*)$. Then, during
\begin{enumerate}
    \item Phase 1, the dynamics will stop before $t_* = 2 \sqrt{\frac{S_0}{\mu}}$ because $S_t \leq \frac{1}{4} \left( \sqrt{\mu}t - 2 \sqrt{S_0}\right)^2$;
    \item Phase 2 with $\Delta:= \left( \frac{m}{\sqrt{2}\sigma_{\text{max}}} + \frac{\eta \mu m^2}{4 \sigma_{\text{max}}^2} \right)$: $\E[S_t] \leq S_0 e^{- 2 \mu \Delta t} + \frac{\eta}{2} \frac{ \left(\mathcal{L}_{\tau} - \mu d \hat{q}^2  \right)}{2 \mu \Delta} \left(1 - e^{- 2 \mu \Delta t}\right)$;
    \item Phase 3 with $\Delta:= \left(\sqrt{\frac{2}{\pi}} \frac{1}{\sigma_{\text{max}}} + \frac{\eta}{\pi} \frac{\mu}{\sigma_{\text{max}}^2}\right)$: $ \E[S_t] \leq S_0 e^{- 2 \mu \Delta t} +  \frac{\eta}{2} \frac{\mathcal{L}_{\tau}}{ 2 \mu \Delta} \left(1 - e^{- 2 \mu \Delta t}\right)$.
\end{enumerate}
\end{lemma}
\begin{proof}[Proof of Lemma~\ref{adp:lemma:SignSGD_dynam_loss}]
We prove each point by leveraging the shape of the law of $X_t$ derived in Lemma~\ref{adp:lemma:three_phases}:
\begin{enumerate}
    \item \textbf{Phase 1:}
    \begin{equation}
        d(f(X_t) - f(X_*)) = - \nabla f(X_t) \sign ( \nabla f(X_t))dt = -\lVert \nabla f(X_t)\rVert_1dt \leq -\lVert \nabla f(X_t)\rVert_2dt
    \end{equation}
    Since $f$ is $\mu-PL$, we have that $-\lVert \nabla f(X_t)\rVert_2^2<-  2 \mu ( f(X_t) - f(X_*))$, which implies that
    \begin{equation}
            f(X_t) - f(X_*) \leq \frac{1}{4} \left( \sqrt{\mu}t - 2 \sqrt{f(X_0) - f(X_*)}\right)^2,
        \end{equation}
        meaning that the dynamics will stop before $t_* = 2 \sqrt{\frac{f(X_0) - f(X_*)}{\mu}}$;
    \item \textbf{Phase 2:} By applying the Itô's Lemma to $f(X_t) - f(X_*)$ and that
    \begin{equation}
        \frac{m}{\sqrt{2}} \Sigma^{-\frac{1}{2}} \nabla f(X_t) + \mathbf{q}^{-} < \erf \left( \frac{\Sigma^{-\frac{1}{2}} \nabla f(X_t)}{\sqrt{2}} \right) < \frac{m}{\sqrt{2}} \Sigma^{-\frac{1}{2}} \nabla f(X_t) + \mathbf{q}^{+},
    \end{equation}
    we have that if $\hat{q}:= \max(q_1,q_2)$,
    \begin{align}
        d(f(X_t) - f(X_*))  \leq & - \left(   \frac{m}{\sqrt{2}} \Sigma^{-\frac{1}{2}} \nabla f(X_t) + \mathbf{q}^{-} \right)^{\top}\nabla f(X_t) dt  + \bigO(\text{Noise}) \\
         & + \frac{\eta}{2} \tr\left[ \nabla^2 f(X_t) \left( I_d - \diag \left(   \frac{m}{\sqrt{2}} \Sigma^{-\frac{1}{2}} \nabla f(X_t) + \mathbf{q}^{-} \right)^2\right) \right]dt \\
        \leq & - \frac{m}{\sqrt{2}}\frac{1}{\sigma_{\text{max}}} \lVert \nabla f(X_t) \rVert_2^2 dt - \hat{q} \lVert \nabla f(X_t) \rVert_1dt + \frac{\eta \mathcal{L}_{\tau}}{2}dt \\
         & - \frac{\eta \mu}{2} \lVert  \frac{m}{\sqrt{2}} \Sigma^{-\frac{1}{2}} \nabla f(X_t) + \mathbf{q}^{-} \rVert_2^2 dt + \bigO(\text{Noise}) \\
         \leq & - \frac{m}{\sqrt{2}}\frac{1}{\sigma_{\text{max}}} \lVert \nabla f(X_t) \rVert_2^2 dt - \hat{q} \lVert \nabla f(X_t) \rVert_1 dt + \frac{\eta \mathcal{L}_{\tau}}{2}dt \\
         & - \frac{\eta \mu m^2 }{4 \sigma_{\text{max}}^2}\lVert \nabla f(X_t) \rVert_2^2 dt - \frac{\eta \mu d \hat{q}^2}{2} dt - \frac{\sqrt{2} m \hat{q}}{\sigma_{\text{max}}}\lVert \nabla f(X_t) \rVert_1 dt \\
         & + \bigO(\text{Noise}) \\
         \leq & - 2 \mu \left( \frac{m}{\sqrt{2}\sigma_{\text{max}}} + \frac{\eta \mu m^2}{4 \sigma_{\text{max}}^2} \right) (f(X_t) - f(X_*)) dt \\
         &  + \frac{\eta}{2} \left(\mathcal{L}_{\tau} - \mu d \hat{q}^2  \right) dt + \bigO(\text{Noise}),
    \end{align}
    which implies that if $k:=2 \mu \left( \frac{m}{\sqrt{2}\sigma_{\text{max}}} + \frac{\eta \mu m^2}{4 \sigma_{\text{max}}^2} \right)$,
    \begin{equation}
        \E[f(X_t) - f(X_*)] \leq (f(X_0) - f(X_*))) e^{- k t} + \frac{\eta \left(\mathcal{L}_{\tau} - \mu d \hat{q}^2  \right)}{2 k} \left(1 - e^{- k t}\right).
    \end{equation}
    \item \textbf{Phase 3:} By applying the Itô's Lemma to $f(X_t) - f(X_*)$, we have that:
    \begin{align}
        d(f(X_t) - f(X_*))  = & - \sqrt{\frac{2}{\pi}} \nabla f(X_t)^{\top}  \Sigma^{-\frac{1}{2}} \nabla f(X_t) dt + \bigO(\text{Noise}) \\
        & + \frac{\eta}{2} \tr \left( \left( I_d - \frac{2}{\pi}\diag \left(\Sigma^{-\frac{1}{2}} \nabla f(X_t) \right)^2 \right) \nabla^2 f(X_t) \right) dt \\
        & \leq -\sqrt{\frac{2}{\pi}} \frac{1}{\sigma_{\text{max}}} \lVert \nabla f(X_t) \rVert_2^2 dt + \bigO(\text{Noise}) \\
        & + \frac{\eta}{2} \tr \left( \nabla^2 f(X_t) \right) dt - \frac{\eta}{\pi} \frac{\mu}{\sigma_{\text{max}}^2}\lVert \nabla f(X_t) \rVert_2^2 dt \\
        & \leq - \left(\sqrt{\frac{2}{\pi}} \frac{1}{\sigma_{\text{max}}} + \frac{\eta}{\pi} \frac{\mu}{\sigma_{\text{max}}^2}\right) \lVert \nabla f(X_t) \rVert_2^2 dt \\
        & + \frac{\eta}{2} Tr(\nabla^2 f(X_t)) dt + \bigO(\text{Noise})
    \end{align}
    Since $f$ is $\mu$-Strongly Convex, $f$ is also $\mu$-PL. Therefore, we have
    \begin{align}
        d(f(X_t) - f(X_*)) \leq &  -2 \mu \left(\sqrt{\frac{2}{\pi}} \frac{1}{\sigma_{\text{max}}} + \frac{\eta}{\pi} \frac{\mu}{\sigma_{\text{max}}^2}\right) (f(X_t) - f(X_*)) dt \\
        & + \frac{\eta}{2} Tr(\nabla^2 f(X_t)) dt + \bigO(\text{Noise}) .
    \end{align}
    Therefore,
    \begin{align}
        d \E[f(X_t) - f(X_*)] \leq - 2 \mu \left(\sqrt{\frac{2}{\pi}} \frac{1}{\sigma_{\text{max}}} + \frac{\eta}{\pi} \frac{\mu}{\sigma_{\text{max}}^2}\right) (\E[f(X_t) - f(X_*)]) dt + \frac{\eta}{2} \mathcal{L}_{\tau} dt,
    \end{align}
    which implies that if $k:=2 \mu \left(\sqrt{\frac{2}{\pi}} \frac{1}{\sigma_{\text{max}}} + \frac{\eta}{\pi} \frac{\mu}{\sigma_{\text{max}}^2}\right)$,
    \begin{equation}
        \E[f(X_t) - f(X_*)] \leq (f(X_0) - f(X_*))) e^{- k t} + \frac{\eta \mathcal{L}_{\tau}}{2 k} \left(1 - e^{- k t}\right).
    \end{equation}
\end{enumerate}
\end{proof}

We can weaken the regularity of $f$ from $\mu$-strongly convex to $\mu$-PL: This results in less tight bounds as expected.

\begin{lemma}[Dynamics of Expected Loss]\label{adp:lemma:SignSGD_dynam_loss_PL_Smooth}
Let $f$ be $\mu$-PL, $L$-smooth, and $S_t:=f(X_t) - f(X_*)$. Then, during
\begin{enumerate}
    \item Phase 1, the dynamics will stop before $t_* = 2 \sqrt{\frac{S_0}{\mu}}$ because $S_t \leq \frac{1}{4} \left( \sqrt{\mu}t - 2 \sqrt{S_0}\right)^2$;
    \item Phase 2 with $\Delta:=  \frac{m}{\sqrt{2}\sigma_{\text{max}}}$: $\E[S_t] \leq S_0 e^{- 2 \mu \Delta t} + \frac{\eta L d }{4 \mu \Delta} \left(1 - e^{- 2 \mu \Delta t}\right)$;
    \item Phase 3 with $\Delta:= \sqrt{\frac{2}{\pi}} \frac{1}{\sigma_{\text{max}}}$: $ \E[S_t] \leq S_0 e^{- 2 \mu \Delta t} +  \frac{\eta L d}{4 \mu \Delta}  \left(1 - e^{- 2 \mu \Delta t}\right)$.
\end{enumerate}
\end{lemma}
\begin{proof}[Proof of Lemma~\ref{adp:lemma:SignSGD_dynam_loss}]
We prove each point by leveraging the shape of the law of $X_t$ derived in Lemma~\ref{adp:lemma:three_phases}:
\begin{enumerate}
    \item \textbf{Phase 1:}
    \begin{equation}
        d(f(X_t) - f(X_*)) = - \nabla f(X_t) \sign ( \nabla f(X_t)) dt = -\lVert \nabla f(X_t)\rVert_1 dt \leq -\lVert \nabla f(X_t)\rVert_2 dt.
    \end{equation}
    Since $f$ is $\mu-PL$, we have that $-\lVert \nabla f(X_t)\rVert_2^2<-  2 \mu ( f(X_t) - f(X_*))$, which implies that
    \begin{equation}
            f(X_t) - f(X_*) \leq \frac{1}{4} \left( \sqrt{\mu}t - 2 \sqrt{f(X_0) - f(X_*)}\right)^2,
        \end{equation}
        meaning that the dynamics will stop before $t_* = 2 \sqrt{\frac{f(X_0) - f(X_*)}{\mu}}$;
    \item \textbf{Phase 2:} By applying the Itô's Lemma to $f(X_t) - f(X_*)$ and that
    \begin{equation}
        \frac{m}{\sqrt{2}} \Sigma^{-\frac{1}{2}} \nabla f(X_t) + \mathbf{q}^{-} < \erf \left( \frac{\Sigma^{-\frac{1}{2}} \nabla f(X_t)}{\sqrt{2}} \right) < \frac{m}{\sqrt{2}} \Sigma^{-\frac{1}{2}} \nabla f(X_t) + \mathbf{q}^{+},
    \end{equation}
    we have that if $\hat{q}:= \max(q_1,q_2)$,
    \begin{align}
        d(f(X_t) - f(X_*))  \leq & - \left(   \frac{m}{\sqrt{2}} \Sigma^{-\frac{1}{2}} \nabla f(X_t) + \mathbf{q}^{-} \right)^{\top}\nabla f(X_t) dt  + \bigO(\text{Noise}) \\
         & + \frac{\eta}{2} \tr\left[ \nabla^2 f(X_t) \left( I_d - \diag \left(   \frac{m}{\sqrt{2}} \Sigma^{-\frac{1}{2}} \nabla f(X_t) + \mathbf{q}^{-} \right)^2\right) \right]dt \\
        \leq & - \frac{m}{\sqrt{2}}\frac{1}{\sigma_{\text{max}}} \lVert \nabla f(X_t) \rVert_2^2 dt - \hat{q} \lVert \nabla f(X_t) \rVert_1dt + \frac{\eta L d}{2}dt \\
         \leq & - 2 \mu \frac{m}{\sqrt{2}\sigma_{\text{max}}} (f(X_t) - f(X_*)) dt + \frac{\eta L d}{2}dt + \bigO(\text{Noise}),
    \end{align}
    which implies that if $ \Delta:= \frac{m}{\sqrt{2}\sigma_{\text{max}}} $,
    \begin{equation}
        \E[f(X_t) - f(X_*)] \leq (f(X_0) - f(X_*))) e^{- 2 \mu  \Delta t} + \frac{\eta L d}{4 \mu \Delta} \left(1 - e^{- 2 \mu \Delta t}\right).
    \end{equation}
    \item \textbf{Phase 3:} By applying the Itô's Lemma to $f(X_t) - f(X_*)$, we have that:
    \begin{align}
        d(f(X_t) - f(X_*))  = & - \sqrt{\frac{2}{\pi}} \nabla f(X_t)^{\top}  \Sigma^{-\frac{1}{2}} \nabla f(X_t) dt + \bigO(\text{Noise}) + \frac{\eta L d}{2} dt \\
        & \leq -\sqrt{\frac{2}{\pi}} \frac{1}{\sigma_{\text{max}}} \lVert \nabla f(X_t) \rVert_2^2 dt  + \bigO(\text{Noise}) + \frac{\eta L d}{2} dt
    \end{align}
    Since $f$ is $\mu$-PL, we have
    \begin{align}
        d(f(X_t) - f(X_*)) \leq &  -2 \mu \sqrt{\frac{2}{\pi}} \frac{1}{\sigma_{\text{max}}} (f(X_t) - f(X_*)) dt  + \frac{\eta L d}{2}dt  + \bigO(\text{Noise}) .
    \end{align}
    Therefore, for $\Delta:= \sqrt{\frac{2}{\pi}} \frac{1}{\sigma_{\text{max}}}$,
    \begin{equation}
        \E[f(X_t) - f(X_*)] \leq (f(X_0) - f(X_*))) e^{- 2 \mu \Delta t} + \frac{\eta L d}{4 \mu \Delta} \left(1 - e^{- 2 \mu \Delta t}\right).
    \end{equation}
\end{enumerate}
\end{proof}

We can weaken the regularity of $f$ from $\mu$-PL to $L$-Smooth: Of course, we can only bound the expected norm of the gradient.

\begin{lemma}[Dynamics of Expected Gradient Norm]\label{adp:lemma:SignSGD_dynam_loss_Smooth}
Let $f$ be $L$-smooth, $\eta_t$ be a learning rate scheduler such that $\lim_{t \rightarrow \infty} \frac{\phi_t^2}{\phi^1_t} \overset{t \rightarrow \infty}{\rightarrow} 0$ and $\phi^1_t \overset{t \rightarrow \infty}{\rightarrow} \infty$, where $\phi^i_t = \int_0^t (\eta_s)^i ds $. Then, during
\begin{enumerate}
    \item Phase 1, $\lVert \nabla f\left(X_{\Tilde{t}^1}\right)\rVert_1 \leq \frac{f(X_0) - f(X_*)}{\phi_t^1} \overset{t \rightarrow \infty}{\rightarrow} 0$;
    \item Phase 2, $$ \left( \frac{m}{\sqrt{2}}\E \lVert \nabla f\left(X_{\Tilde{t}^{(1,2)}}\right)\rVert_2^2 + \hat{q} \sigma_{\text{max}} \E \lVert \nabla f\left(X_{\Tilde{t}^{(2,2)}}\right)\rVert_1 \right) \leq \sigma_{\text{max}} \left( \frac{f(X_0) - f(X_*)}{\phi^1_t} + \frac{\eta L d}{2} \frac{\phi_t^2}{\phi^1_t} \right) \overset{t \rightarrow \infty}{\rightarrow} 0;$$
    \item Phase 3, $\E \lVert \nabla f\left(X_{\Tilde{t}^3}\right)\rVert_2^2 \leq \sqrt{\frac{\pi}{2}} \frac {\sigma_{\text{max}} \eta L d}{2} \frac{\phi_t^2}{\phi^1_t} + \sqrt{\frac{\pi}{2}} \sigma_{\text{max}}  \frac{f(X_0) - f(X_*)}{\phi^1_t} \overset{t \rightarrow \infty}{\rightarrow} 0$;
\end{enumerate}
where $\Tilde{t}^1$, $\Tilde{t}^{(1,2)}$, $\Tilde{t}^{(2,2)}$, and $\Tilde{t}^3$ are random times with distribution $\frac{\eta_t}{\phi^1_t}$.
\end{lemma}
\begin{proof}[Proof of Lemma~\ref{adp:lemma:SignSGD_dynam_loss}]
We prove each point by leveraging the shape of the law of $X_t$ derived in Lemma~\ref{adp:lemma:three_phases}:
\begin{enumerate}
    \item \textbf{Phase 1:}
    \begin{align}
        d(f(X_t) - f(X_*)) & = - \eta_t \nabla f(X_t) \sign ( \nabla f(X_t)) dt = - \eta_t \lVert \nabla f(X_t)\rVert_1 dt \\
        & = - \phi_t^1 \frac{\eta_t \lVert \nabla f(X_t)\rVert_1 }{\phi_t^1} dt
    \end{align}
    Therefore, by integrating over time and using the law of the unconscious statistician
    \begin{equation}
        \lVert \nabla f\left(X_{\Tilde{t}^1}\right)\rVert_1 \leq \frac{f(X_0) - f(X_*)}{\phi_t^1} \overset{t \rightarrow \infty}{\rightarrow} 0;
    \end{equation}
    \item \textbf{Phase 2:} By applying the Itô's Lemma to $f(X_t) - f(X_*)$ and that
    \begin{equation}
        \frac{m}{\sqrt{2}} \Sigma^{-\frac{1}{2}} \nabla f(X_t) + \mathbf{q}^{-} < \erf \left( \frac{\Sigma^{-\frac{1}{2}} \nabla f(X_t)}{\sqrt{2}} \right) < \frac{m}{\sqrt{2}} \Sigma^{-\frac{1}{2}} \nabla f(X_t) + \mathbf{q}^{+},
    \end{equation}
    Similar to what we have shown above, we have that
    \begin{align}
        d(f(X_t) - f(X_*))  \leq & - \frac{m}{\sqrt{2}}\frac{1}{\sigma_{\text{max}}} \eta_t \lVert \nabla f(X_t) \rVert_2^2 dt - \eta_t \hat{q} \lVert \nabla f(X_t) \rVert_1dt \\
        + & \eta_t^2 \frac{\eta L d}{2}dt + \bigO(\text{Noise}).
    \end{align}
    Therefore, by integrating over time and using the law of the unconscious statistician we have
    \begin{equation}
         \frac{m}{\sqrt{2}}\E \lVert \nabla f\left(X_{\Tilde{t}^{(1,2)}}\right)\rVert_2^2 + \hat{q} \sigma_{\text{max}} \E \lVert \nabla f\left(X_{\Tilde{t}^{(2,2)}}\right)\rVert_1  \leq \frac{\sigma_{\text{max}}}{\phi^1_t} \left( f(X_0) - f(X_*) + \frac{\eta L d \phi_t^2}{2} \right) \overset{t \rightarrow \infty}{\rightarrow} 0;
    \end{equation}
    \item \textbf{Phase 3:} By applying the Itô's Lemma to $f(X_t) - f(X_*)$, we have that:
    \begin{align}
        d(f(X_t) - f(X_*)) \leq -\sqrt{\frac{2}{\pi}} \frac{1}{\sigma_{\text{max}}} \eta_t \lVert \nabla f(X_t) \rVert_2^2 dt  + \bigO(\text{Noise}) + \eta_t^2 \frac{\eta L d}{2} dt
    \end{align}
    Therefore, by integrating over time and using the law of the unconscious statistician we have
    \begin{equation}
        \E \lVert \nabla f\left(X_{\Tilde{t}^3}\right)\rVert_2^2 \leq \sqrt{\frac{\pi}{2}} \frac {\sigma_{\text{max}} \eta L d}{2} \frac{\phi_t^2}{\phi^1_t} + \sqrt{\frac{\pi}{2}} \sigma_{\text{max}}  \frac{f(X_0) - f(X_*)}{\phi^1_t} \overset{t \rightarrow \infty}{\rightarrow} 0.
    \end{equation}
\end{enumerate}
\end{proof}

\begin{lemma}\label{adp:lemma:Schedulers}
    Under the assumptions of Lemma~\ref{adp:lemma:SignSGD_dynam_loss_Insights}, for any stepsize scheduler $\eta_t$ such that
    \begin{equation}
        \int_0^\infty \eta_s ds = \infty \text{ and } \lim_{t \rightarrow \infty} \eta_t = 0 \implies
        \E[f(X_t) - f(X_*)] \overset{t \rightarrow \infty}{\rightarrow}  0.
    \end{equation}
\end{lemma}

\begin{proof}[Proof of Lemma~\ref{adp:lemma:Schedulers}] For any scheduler $\eta_k$ used in
\begin{align} \label{adp:eq:SignSGD_Discr_Update_Extended}
x_{k+1} = x_k - \eta \eta_k \sign \left(\nabla f_{\gamma_k }(x_k) \right),
\end{align}
the SDE of Phase 3 is
\begin{equation} \label{adp:sde:signsgd_ph3_Insights_Ext}
            d X_t = - \sqrt{\frac{2}{\pi}} \Sigma^{-\frac{1}{2}} \nabla f(X_t) \eta_t dt + \sqrt{\eta} \eta_t \sqrt{I_d - \frac{2}{\pi}\diag \left(\Sigma^{-\frac{1}{2}} \nabla f(X_t) \right)^2} d W_t.
        \end{equation}
Therefore, analogously to the calculations in Lemma~\ref{adp:lemma:SignSGD_dynam_loss}, we have that
\begin{equation}
            \E[f(X_t) - f(X_*)] \leq \frac{f(X_0) - f(X_*) + \frac{\eta \mathcal{L}_{\tau}}{2} \int_0^t e^{2 \mu  \int_0^s \left(\sqrt{\frac{2}{\pi}} \frac{1}{\sigma_{\text{max}}} \eta_l + \frac{\eta}{\pi} \frac{\mu}{\sigma_{\text{max}}^2} \eta^2_l \right) dl} \eta^2_s ds}{e^{2 \mu  \int_0^t \left(\sqrt{\frac{2}{\pi}} \frac{1}{\sigma_{\text{max}}} \eta_s + \frac{\eta}{\pi} \frac{\mu}{\sigma_{\text{max}}^2} \eta^2_s \right) ds}}.
\end{equation}
Therefore, using l'Hôpital's rule we have that
\begin{equation}
        \int_0^\infty \eta_s ds = \infty \text{ and } \lim_{t \rightarrow \infty} \eta_t = 0 \implies
        \E[f(X_t) - f(X_*)] \overset{t \rightarrow \infty}{\rightarrow}  0.
\end{equation}
\end{proof}

\begin{lemma}
\label{adp:lemma:SignSGD_StaDistr}
Let $H = \diag (\lambda_1, \dots, \lambda_d)$ and $M_t:=e^{-2 \left(\sqrt{\frac{2}{\pi}} \Sigma^{-\frac{1}{2}}H + \frac{\eta}{\pi} \Sigma^{-1} H^2 \right) t}$. Then,
\begin{enumerate}
    \item $\E  \left[ X_t \right] = e^{- \sqrt{\frac{2}{\pi}} \Sigma^{-\frac{1}{2}} H t} X_0$;
    \item $ Var  \left[ X_t \right] = \left( M_t - e^{-2 \sqrt{\frac{2}{\pi}} \Sigma^{-\frac{1}{2}} H t} \right) X_0^2 + \frac{\eta}{2} \left( \sqrt{\frac{2}{\pi}} I_d + \frac{\eta}{\pi} H \Sigma^{-\frac{1}{2}}\right)^{-1} H^{-1} \Sigma^{\frac{1}{2}} \left( I_d - M_t \right)$.
\end{enumerate}
\end{lemma}
\begin{proof}[Proof of Lemma~\ref{adp:lemma:SignSGD_StaDistr}]
The proof is straightforward: The expected value derivation leverages the martingale property of the Brownian motion, while that of the variance uses Itô's Isometry.
\end{proof}

\begin{lemma}\label{adp:lemma:SignSGD_dynam_quad_loss}
Let $H = \diag (\lambda_1, \dots, \lambda_d)$. Then, $\E \left[\frac{X_t^{\top} H X_t}{2}\right] $ is equal to
    \begin{equation}
    \sum_{i=1}^{d} \frac{\lambda_i (X^i_0)^2}{2} e^{- 2\lambda_i\left( \sqrt{\frac{2}{\pi}} \frac{ 1}{\sigma_i} + \frac{ \lambda_i \eta}{\pi \sigma_i^2} \right) t} + \frac{\eta}{4\left( \sqrt{\frac{2}{\pi}} \frac{ 1}{\sigma_i} + \frac{ \lambda_i \eta}{\pi \sigma_i^2} \right)} \left( 1 - e^{- 2 \lambda_i \left( \sqrt{\frac{2}{\pi}} \frac{ 1}{\sigma_i} + \frac{ \lambda_i \eta}{\pi \sigma_i^2} \right) t} \right).
\end{equation}

\end{lemma}
\begin{proof}[Proof of Lemma~\ref{adp:lemma:SignSGD_dynam_quad_loss}]
Since the matrix $H$ is diagonal, we focus on a single component. We apply the Itô's Lemma to $\frac{\lambda_i (X^i_t)^2}{2}$:
\begin{equation}
    d \left( \frac{\lambda_i (X^i_t)^2}{2} \right) = - 2 \sqrt{\frac{2}{\pi}} \frac{ \lambda_i}{\sigma_i} \frac{\lambda_i (X^i_t)^2}{2} dt + \frac{\eta \lambda_i}{2} dt - \frac{2 \lambda_i^2 \eta}{\pi \sigma_i^2} \frac{\lambda_i (X^i_t)^2}{2}dt + \bigO(\text{Noise}),
\end{equation}
which implies that
\begin{equation}
    \E \left[\frac{\lambda_i (X^i_t)^2}{2} \right] = \frac{\lambda_i (X^i_0)^2}{2} e^{- 2\left( \sqrt{\frac{2}{\pi}} \frac{ \lambda_i}{\sigma_i} + \frac{ \lambda_i^2 \eta}{\pi \sigma_i^2} \right) t} + \frac{\eta}{4\left( \sqrt{\frac{2}{\pi}} \frac{ 1}{\sigma_i} + \frac{ \lambda_i \eta}{\pi \sigma_i^2} \right)} \left( 1 - e^{- 2\left( \sqrt{\frac{2}{\pi}} \frac{ \lambda_i}{\sigma_i} + \frac{ \lambda_i^2 \eta}{\pi \sigma_i^2} \right) t} \right).
\end{equation}
Therefore,
\begin{equation}
    \E \left[\frac{X_t^{\top} H X_t}{2}\right] = \sum_{i=1}^{d} \frac{\lambda_i (X^i_0)^2}{2} e^{- 2\lambda_i\left( \sqrt{\frac{2}{\pi}} \frac{ 1}{\sigma_i} + \frac{ \lambda_i \eta}{\pi \sigma_i^2} \right) t} + \frac{\eta}{4\left( \sqrt{\frac{2}{\pi}} \frac{ 1}{\sigma_i} + \frac{ \lambda_i \eta}{\pi \sigma_i^2} \right)} \left( 1 - e^{- 2 \lambda_i \left( \sqrt{\frac{2}{\pi}} \frac{ 1}{\sigma_i} + \frac{ \lambda_i \eta}{\pi \sigma_i^2} \right) t} \right).
\end{equation}
\end{proof}

\begin{lemma}\label{adp:lemma:SignSGD_dynam_wild_noise}
    Under the assumptions of Corollary~\ref{adp:thm:SignSGD_SDE_Simplified_WildNoise}, where  $\nabla f_{\gamma}(x) = \nabla f(x) +  \sqrt{\Sigma} Z$, we have that the dynamics of SignSGD in \textbf{Phase 3} is:
    \begin{equation} \label{adp:sde:signsgd_ph3_wn}
            d X_t = - \sqrt{\frac{1}{2}} \Sigma^{-\frac{1}{2}} \nabla f(X_t) dt + \sqrt{\eta} \sqrt{I_d - \frac{1}{2}\diag \left(\Sigma^{-\frac{1}{2}} \nabla f(X_t) \right)^2} d W_t.
        \end{equation}
\end{lemma}
\begin{proof}[Proof of Lemma~\ref{adp:lemma:SignSGD_dynam_wild_noise}]
We apply Eq.~\ref{adp:eq:SignSGD_SDE_Simplified_WildNoise} with $\nu=2$ and linearly approximate $\Xi(x)$ as $\vert x \vert < 1$, where $2\Xi(x) \sim \frac{x}{\sqrt{2}}$.
\end{proof}

\subsection{Alternative Noise Assumptions}\label{adp:sec:AltNoiseAss}

\begin{figure}%
   \centering
    \subfloat[$\Sigma(x) := \sigma^2 f(x_*) \nabla^2 f(x_*)$.]{{\includegraphics[width=0.32\linewidth]{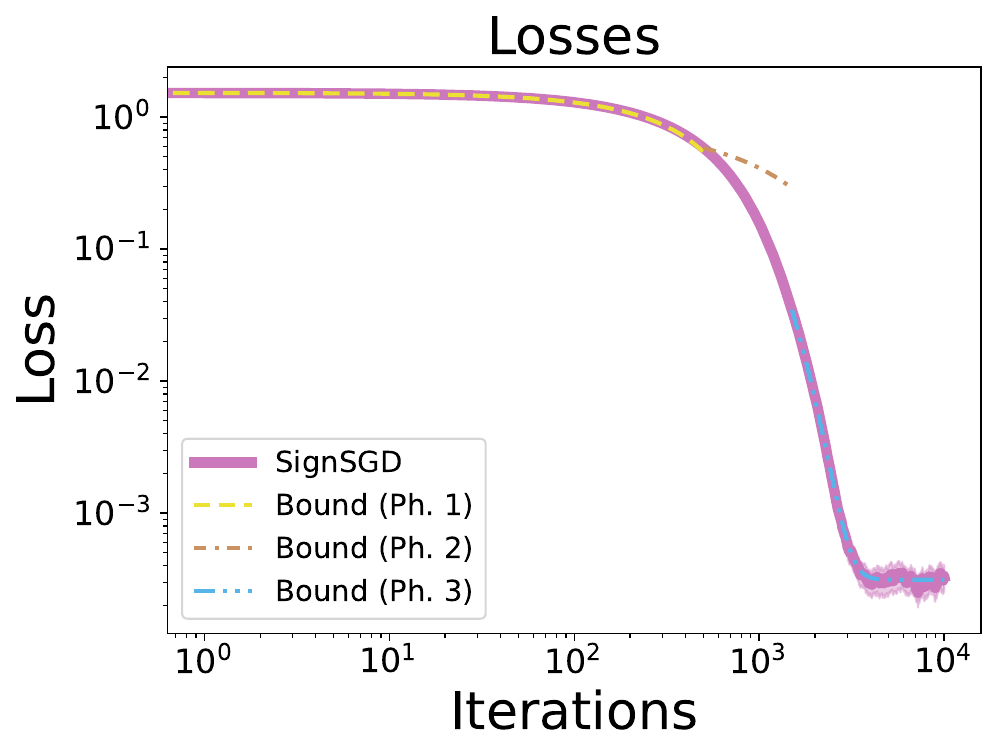} }}%
    \subfloat[$\Sigma(x) := \sigma^2 f(x) \nabla^2 f(x)$.]{{\includegraphics[width=0.32\linewidth]{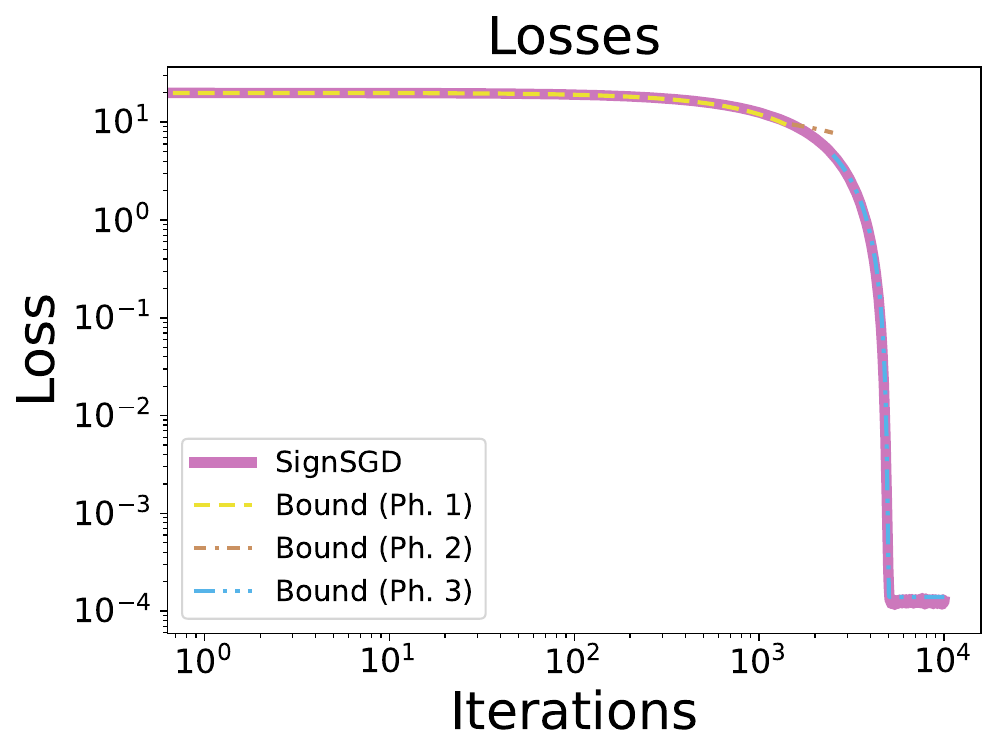} }}
    \subfloat[$\Sigma(x) := \sigma^2 f(x) I_d$.]{{\includegraphics[width=0.32\linewidth]{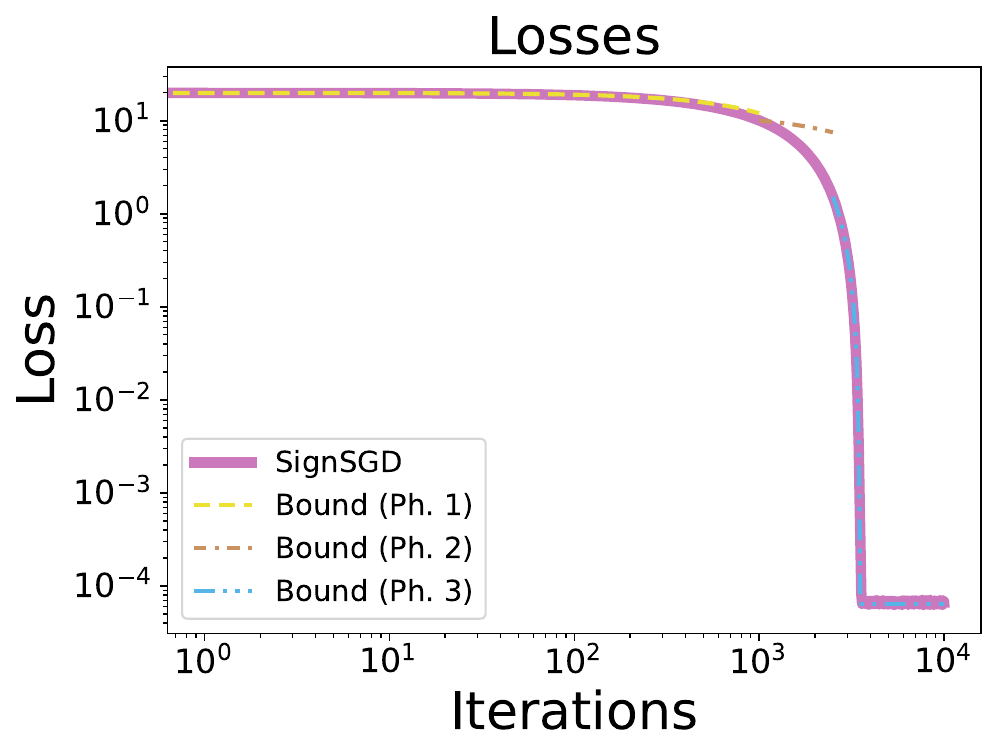} }} 
    \caption{Empirical validation of the bounds for SignSGD derived for the noise structure: $\Sigma(x) := \sigma^2 f(x_*) \nabla^2 f(x_*)$ (left), $\Sigma(x) := \sigma^2 f(x) \nabla^2 f(x)$ (center), $\Sigma(x) := \sigma^2 f(x) I_d$ (right). Each empirical validation has been carried out on strongly convex quadratic loss functions. The experiments are averaged over 500 runs.}%
    \label{adp:fig:AlternativeNoise}%
\end{figure}

In this subsection, we report the consequences of assuming different noise structures. We do not provide the proofs as they mimic those of Corollary~\ref{adp:thm:SignSGD_SDE_Simplified} and Lemma~\ref{adp:lemma:three_phases}. We validate our results in Figure~\ref{adp:fig:AlternativeNoise}.

\paragraph{Assumption from \citep{ziyin2021strength}.} As per Eq. (16) in Corollary 2 of \citep{ziyin2021strength}, we take $\Sigma := \sigma^2 f(x_*) \nabla^2 f(x_*)$, where we added the constant $\sigma^2$ as a parameter to control the scale of the noise and $f(x_*)>0$. Under this assumption, we have that for $Y_t := \frac{\nabla^2 f(x_*)^{-\frac{1}{2}} \nabla f(X_t)}{\sqrt{2  \nabla f(x_*)} \sigma}$ and $\mathcal{S}_d(X_t):=\E_{\gamma}[(\sign(\nabla f_\gamma(X_t))(\sign(\nabla f_\gamma(X_t))^{\top}]$, Corollary~\ref{adp:thm:SignSGD_SDE_Simplified} becomes:
\begin{align}
d X_t = - \erf \left( Y_t \right) dt + \sqrt{\eta} \sqrt{\mathcal{S}_d(X_t) - \erf \left(Y_t \right) \erf \left(Y_t \right)^{\top}} d W_t.
\end{align}
As a consequence, Lemma~\ref{adp:lemma:three_phases} becomes:
\begin{lemma}
Let $f$ be $\mu$-strongly convex, $Tr(\nabla^2 f(x)) \leq \mathcal{L}_{\tau}$, $\lambda_{\text{max}}$ be the largest eigenvalue of $\nabla^2 f(x_*)$, and $S_t:=f(X_t) - f(x_*)$. Then, during
\begin{enumerate}
    \item Phase 1, the loss will reach $0$ before $t_* = 2 \sqrt{\frac{S_0}{\mu}}$ because $S_t \leq \frac{1}{4} \left( \sqrt{\mu}t - 2 \sqrt{S_0}\right)^2$;
    \item Phase 2 with $\Delta:= \left( \frac{m}{\sqrt{2 f(x_*)}\sigma_{\text{max}}\sqrt{\lambda_{\text{max}}}} + \frac{\eta \mu m^2}{4 f(x_*) \sigma_{\text{max}}^2 \lambda_{\text{max}} } \right)$: $\E[S_t] \leq S_0 e^{- 2 \mu \Delta t} + \frac{\eta}{2} \frac{ \left(\mathcal{L}_{\tau} - \mu d \hat{q}^2  \right)}{2 \mu \Delta} \left(1 - e^{- 2 \mu \Delta t}\right)$;
    \item Phase 3 with $\Delta:= \left(\sqrt{\frac{2}{\pi}} \frac{1}{\sqrt{ f(x_*)}\sigma_{\text{max}}\sqrt{\lambda_{\text{max}}}} + \frac{\eta}{\pi} \frac{\mu}{f(x_*) \sigma_{\text{max}}^2 \lambda_{\text{max}}}\right)$: $ \E[S_t] \leq S_0 e^{- 2 \mu \Delta t} +  \frac{\eta}{2} \frac{\mathcal{L}_{\tau}}{ 2 \mu \Delta} \left(1 - e^{- 2 \mu \Delta t}\right)$.
\end{enumerate}
\end{lemma}

\paragraph{Assumption from \citep{wojtowytsch2024stochastic}.} \citep{wojtowytsch2024stochastic} discusses two possible assumptions on $\Sigma$: $\|\Sigma(x)\| \leq C f(x)$ and $\|\Sigma(x)\| \leq C f(x)\left[1+|x|^2\right]$. As Section 2.4, they ultimately use $\Sigma = C f(x) I_d$. Therefore, we set $\Sigma := \sigma^2 f(x) I_d$, where we replace the constant by $\sigma^2$ to maintain consistency with the rest of our chapter. Under this assumption, we have that for $Y_t := \frac{\nabla f(X_t)}{\sqrt{2  f(x)} \sigma}$, Corollary~\ref{adp:thm:SignSGD_SDE_Simplified} becomes:
\begin{align}
d X_t = - \erf \left( Y_t \right) dt + \sqrt{\eta} \sqrt{I_d - \diag(\erf \left(Y_t \right))^2} d W_t.
\end{align}
As a consequence, Lemma~\ref{adp:lemma:three_phases} becomes:
\begin{lemma}
Let $f$ be $\mu$-strongly convex, $Tr(\nabla^2 f(x)) \leq \mathcal{L}_{\tau}$, and $S_t:=f(X_t) - f(X_*)$. Then, during
\begin{enumerate}
    \item Phase 1, the loss will reach $0$ before $t_* = 2 \sqrt{\frac{S_0}{\mu}}$ because $S_t \leq \frac{1}{4} \left( \sqrt{\mu}t - 2 \sqrt{S_0}\right)^2$;
    \item Phase 2 with $\beta := \frac{\eta}{2} \left( \mathcal{L}_{\tau} - \mu d \hat{q}^2 - \frac{m^2 \mu^2}{\sigma^2}\right)$ and $\alpha:=  \frac{\sqrt{2} m \mu}{\sigma}$,
    \begin{equation}
        \E[S_t] \leq \frac{\beta^2 \left( \mathcal{W}\left( \frac{(\beta + \sqrt{S_0} \alpha)}{\beta} \exp\left(-\frac{\alpha^2 t - 2 \sqrt{S_0} \alpha}{2 \beta} - 1 \right) \right) + 1 \right)^2}{\alpha^2} \overset{t \rightarrow \infty}{\rightarrow} \frac{\beta^2}{\alpha^2};
    \end{equation}
    \item Phase 3 with $\beta := \eta \left( \frac{\mathcal{L}_{\tau}}{2} - \frac{2 \mu^2}{\pi \sigma^2}\right)$ and $\alpha:= 2 \sqrt{\frac{2}{\pi}} \frac{\mu}{\sigma}$,
    \begin{equation}
        \E[S_t] \leq \frac{\beta^2 \left( \mathcal{W}\left( \frac{(\beta + \sqrt{S_0} \alpha)}{\beta} \exp\left(-\frac{\alpha^2 t - 2 \sqrt{S_0} \alpha}{2 \beta} - 1 \right) \right) + 1 \right)^2}{\alpha^2} \overset{t \rightarrow \infty}{\rightarrow} \frac{\beta^2}{\alpha^2},
    \end{equation}
\end{enumerate}
where $\mathcal{W}$ is the Lambert $\mathcal{W}$ function.
\end{lemma}

\paragraph{Assumption from \citep{wu2022alignment}.} \citep{wu2022alignment} proposes a novel structure of $\Sigma$ as being aligned with the Fisher Information Matrix and proportional to the loss function. Consistently with this, we take $\Sigma := \sigma^2 f(x) \nabla^2 f(x)$, where we changed the constants to $\sigma^2$ to maintain consistency with the rest of our chapter. Under this assumption, we have that for $Y_t := \frac{ (\nabla^2 f(X_t))^{-\frac{1}{2}}\nabla f(X_t)}{\sqrt{2  \nabla f(x)} \sigma}$ and $\mathcal{S}_d(X_t):=\E_{\gamma}[(\sign(\nabla f_\gamma(X_t))(\sign(\nabla f_\gamma(X_t))^{\top}]$, Corollary~\ref{adp:thm:SignSGD_SDE_Simplified} becomes:
\begin{align}
d X_t = - \erf \left( Y_t \right) dt + \sqrt{\eta} \sqrt{\mathcal{S}_d(X_t) - \erf \left(Y_t \right) \erf \left(Y_t \right)^{\top}} d W_t.
\end{align}
As a consequence, Lemma~\ref{adp:lemma:three_phases} becomes:
\begin{lemma}
Let $f$ be $\mu$-strongly convex, $L$-smooth,  $Tr(\nabla^2 f(x)) \leq \mathcal{L}_{\tau}$, and $S_t:=f(X_t) - f(X_*)$. Then, during
\begin{enumerate}
    \item Phase 1, the loss will reach $0$ before $t_* = 2 \sqrt{\frac{S_0}{\mu}}$ because $S_t \leq \frac{1}{4} \left( \sqrt{\mu}t - 2 \sqrt{S_0}\right)^2$;
    \item Phase 2 with $\beta := \frac{\eta}{2} \left( \mathcal{L}_{\tau} - \mu d \hat{q}^2 - \frac{m^2 \mu^2}{\sigma^2 L }\right)$ and $\alpha:=  \frac{\sqrt{2} m \mu}{\sqrt{L}\sigma}$,
    \begin{equation}
        \E[S_t] \leq \frac{\beta^2 \left( \mathcal{W}\left( \frac{(\beta + \sqrt{S_0} \alpha)}{\beta} \exp\left(-\frac{\alpha^2 t - 2 \sqrt{S_0} \alpha}{2 \beta} - 1 \right) \right) + 1 \right)^2}{\alpha^2} \overset{t \rightarrow \infty}{\rightarrow} \frac{\beta^2}{\alpha^2};
    \end{equation}
    \item Phase 3 with $\beta := \eta \left( \frac{\mathcal{L}_{\tau}}{2} - \frac{2 \mu^2}{\pi \sigma^2 L }\right)$ and $\alpha:= 2 \sqrt{\frac{2}{\pi}} \frac{\mu}{\sqrt{L}\sigma}$,
    \begin{equation}
        \E[S_t] \leq \frac{\beta^2 \left( \mathcal{W}\left( \frac{(\beta + \sqrt{S_0} \alpha)}{\beta} \exp\left(-\frac{\alpha^2 t - 2 \sqrt{S_0} \alpha}{2 \beta} - 1 \right) \right) + 1 \right)^2}{\alpha^2} \overset{t \rightarrow \infty}{\rightarrow} \frac{\beta^2}{\alpha^2},
    \end{equation}
\end{enumerate}
where $\mathcal{W}$ is the Lambert $\mathcal{W}$ function.
\end{lemma}

\begin{figure}[H]
   \centering
    \subfloat[$v = 5$, $d=50$.]{{\includegraphics[width=0.48\linewidth]{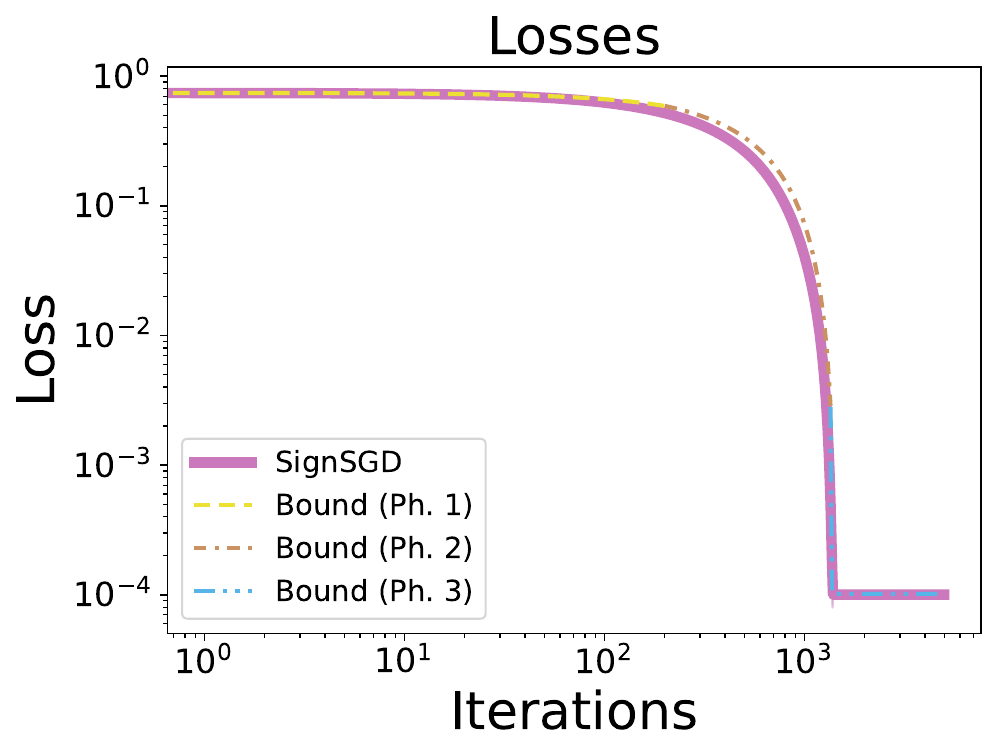} }}%
    \subfloat[$v = 50$, $d=500$.]{{\includegraphics[width=0.48\linewidth]{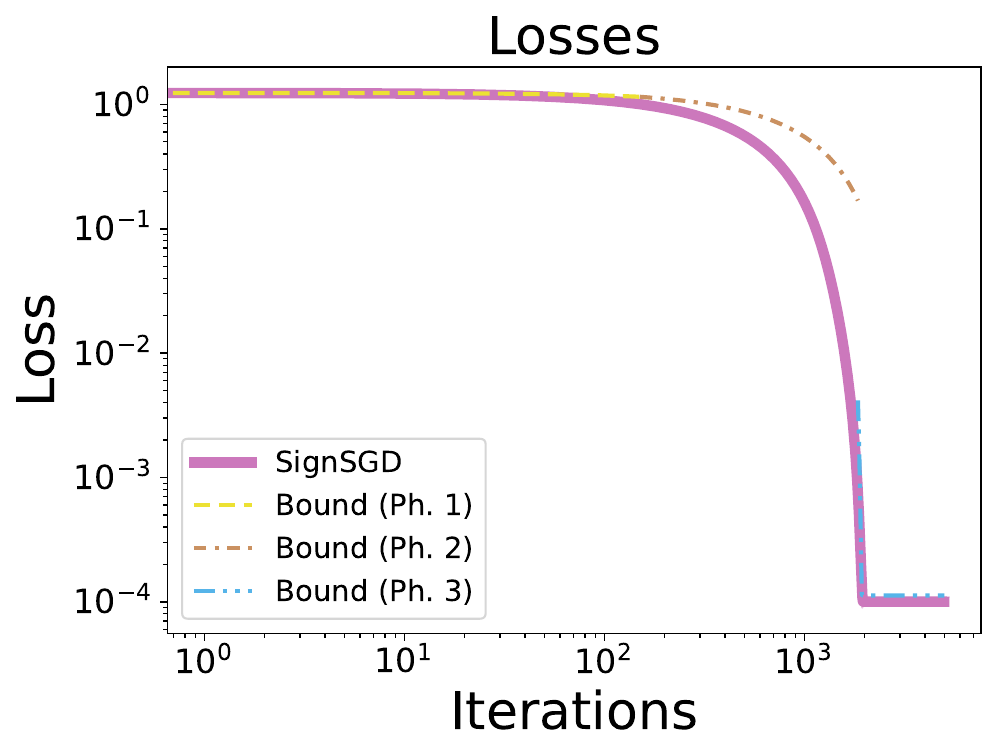} }}
    \caption{Empirical validation of the bounds for SignSGD derived in Lemma~\ref{adp:lemma:ICLR}: In both experiments, $\alpha=0.25$, $\beta=2$, $\eta=0.001$, $B=256$, $N=10000$, and trajectories are averaged over $500$ runs.}%
    \label{adp:fig:ICLR}%
\end{figure}

\paragraph{Assumption from \citep{paquette20244}.} In this section, we adopt the notation of \citep{paquette20244}. As per Eq. 5 of \citep{paquette20244}, the loss function can be rewritten as
\begin{equation}
    f(\theta)= \frac{1}{2} \langle D(W \theta-b),(W \theta-b)\rangle, \quad \text { where } D=\operatorname{diag}\left(j^{-2 \alpha}\right) \in \mathbb{R}^{v \times v}.
\end{equation}
Without loss of generality, we define $\phi:= W \theta-b$, which implies that
\begin{equation}
    f(\theta)= \frac{\phi^{\top} D \phi}{2}, \quad \text { where } D=\operatorname{diag}\left(j^{-2 \alpha}\right) \in \mathbb{R}^{v \times v}, \text{ where }, 1 \leq j \leq v.
\end{equation}
The stochastic gradient is unbiased and its covariance is the well-known $B \Sigma(\phi) = (\phi^{\top} D \phi) D + D \phi \phi^{\top} D = 2 f(\phi) D + \nabla f(\phi) \nabla f(\phi)^{\top}$, where $B$ is the batch size. Under this assumption,  we have that for $Y_t := \frac{\sqrt{B}(\Sigma(\phi_t))^{-\frac{1}{2}}\nabla f(\phi_t)}{\sqrt{2}}$ and $\mathcal{S}(\phi_t)=\mathbb{E}[(Sign(\nabla f_{\gamma}(\phi_t))(Sign(\nabla f_{\gamma}(\phi_t))^{\top}]$, Corollary~\ref{adp:thm:SignSGD_SDE_Simplified} becomes:
\begin{align}
d \phi_t = - Erf \left( Y_t \right) dt + \sqrt{\eta} \sqrt{\mathcal{S}(\phi_t) - Erf \left(Y_t \right) Erf \left(Y_t \right)^{\top}} d W_t.
\end{align}
As a consequence, Lemma~\ref{adp:lemma:three_phases} becomes:
\begin{lemma}\label{adp:lemma:ICLR}
    Let $f$ be as above, $f_t:=f(\phi_t)$, and $\mathcal{L}_{\tau} := Tr(D)$. Let $\mu$ be the minimum eigenvalue of $D$, and $L$ be its maximum one. Then, during
    \begin{enumerate}
        \item Phase 1, the loss will reach $0$ before $t_* = 2 \sqrt{\frac{S_0}{\mu}}$ because $f_t \leq \frac{1}{4} \left( \sqrt{\mu}t - 2 \sqrt{f_0}\right)^2$;
        \item Phase 2 with $\beta := \frac{\eta}{2}  \mathcal{L}_{\tau}$ and $\alpha:=  \frac{ m \mu \sqrt{B}}{\sqrt{2 L}}$,
        \begin{equation}
        \mathbb{E}[S_t] \leq \frac{\beta^2 \left( \mathcal{W}\left( \frac{(\beta + \sqrt{S_0} \alpha)}{\beta} \exp\left(-\frac{\alpha^2 t - 2 \sqrt{S_0} \alpha}{2 \beta} - 1 \right) \right) + 1 \right)^2}{\alpha^2} \overset{t \rightarrow \infty}{\rightarrow} \frac{\beta^2}{\alpha^2};
        \end{equation}
        \item  Phase 3 with $\beta := \frac{\eta}{2}  \mathcal{L}_{\tau}$ and $\alpha:= \sqrt{\frac{2}{\pi}} \frac{\mu \sqrt{B}}{\sqrt{L}}$;
        \begin{equation}
        \mathbb{E}[S_t] \leq \frac{\beta^2 \left( \mathcal{W}\left( \frac{(\beta + \sqrt{S_0} \alpha)}{\beta} \exp\left(-\frac{\alpha^2 t - 2 \sqrt{S_0} \alpha}{2 \beta} - 1 \right) \right) + 1 \right)^2}{\alpha^2} \overset{t \rightarrow \infty}{\rightarrow} \frac{\beta^2}{\alpha^2},
        \end{equation}
    \end{enumerate}
where $\mathcal{W}$ is the Lambert $\mathcal{W}$ function.
\end{lemma} See Figure~\ref{adp:fig:ICLR} for an empirical validation.

\subsection{Formal derivation - RMSprop} \label{adp:sec:formal_RMSprop}

\begin{figure}[H]%
    \centering
    \subfloat{{\includegraphics[width=0.35\linewidth]{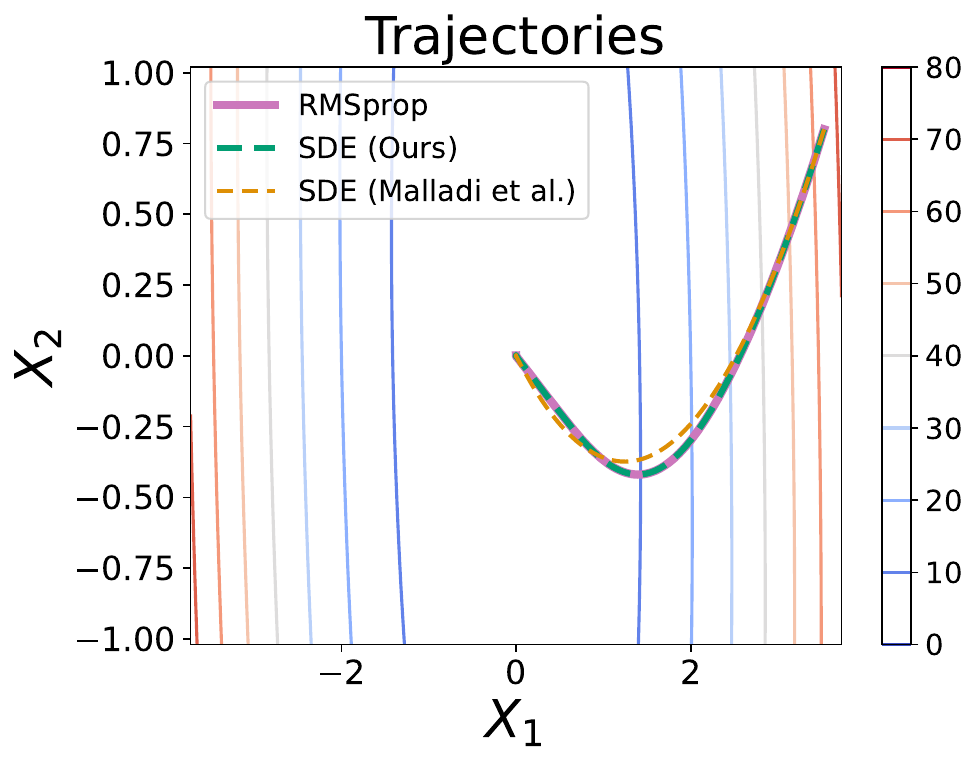} }}%
    \hspace{1.6cm}\subfloat{{\includegraphics[width=0.35\linewidth]{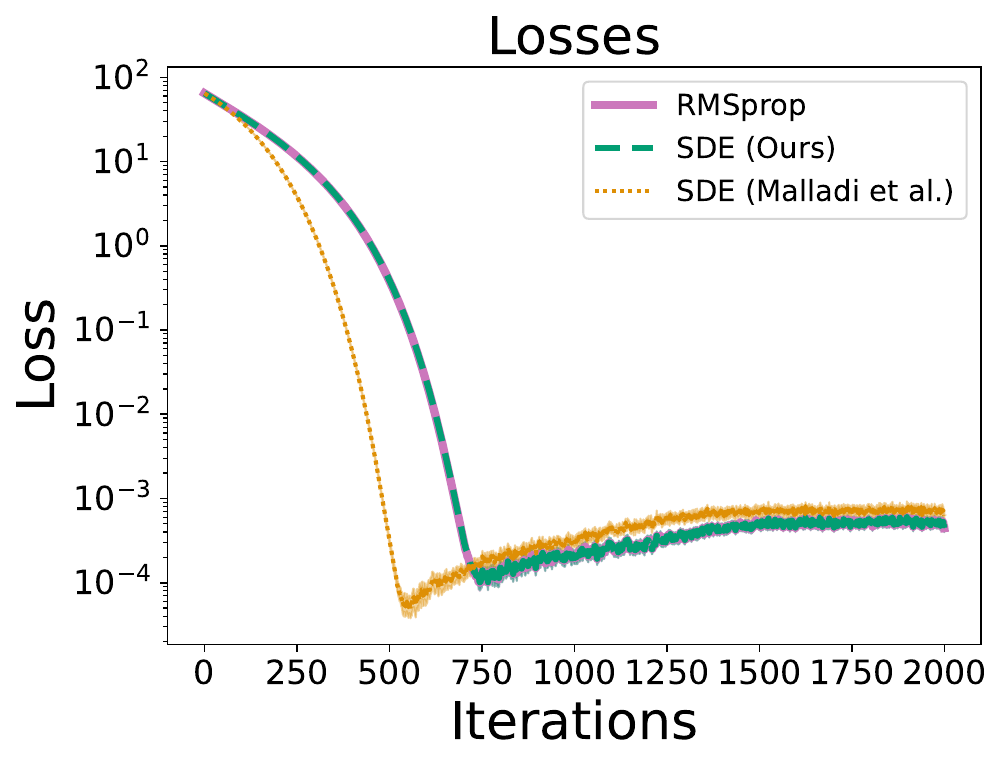} }} \\
    \subfloat{{\includegraphics[width=0.35\linewidth]{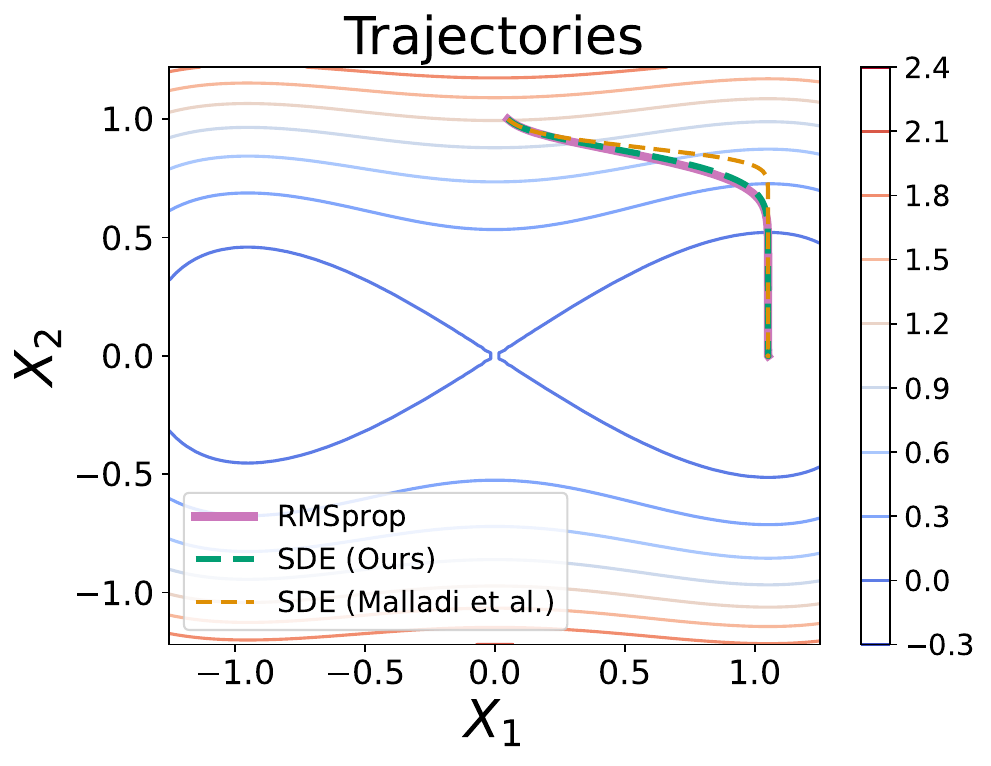} }}%
    \hspace{1.6cm}\subfloat{{\includegraphics[width=0.35\linewidth]{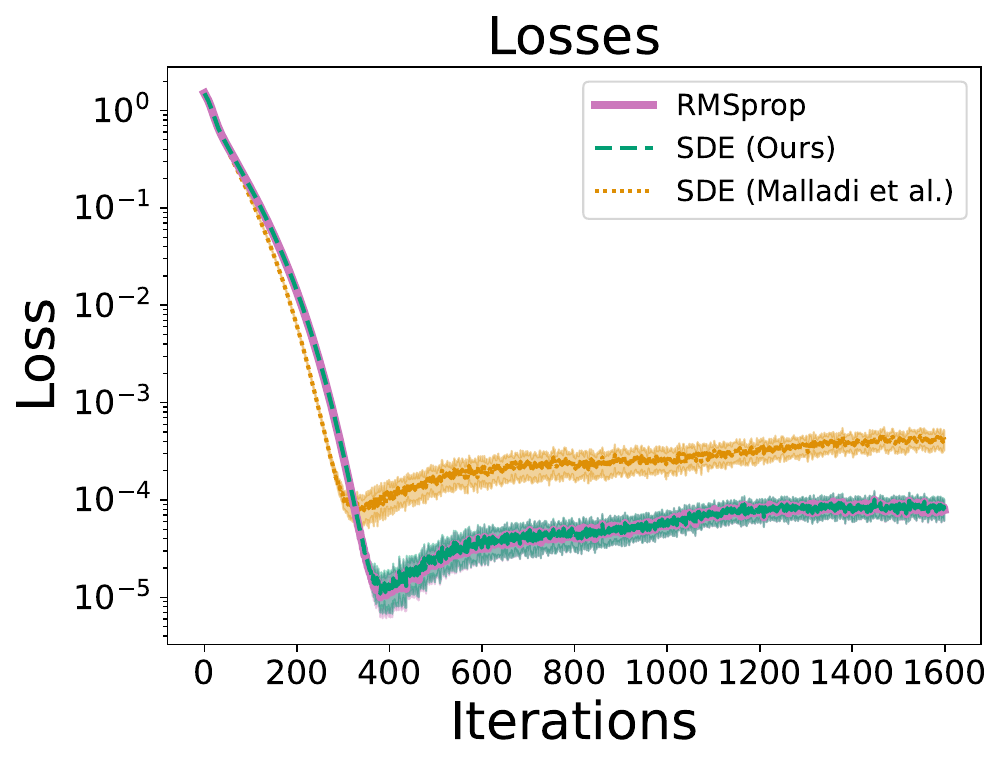} }}%
    \caption{The first two subfigures on the left compare our SDE, that from \citet{Malladi2022AdamSDE}, and RMSprop in terms of trajectories and  $f(x)$, respectively, for a convex quadratic function. The other subfigures do the same for an embedded saddle, and one can observe that our SDE tracks RMSprop more faithfully.}
\label{adp:fig:RMSprop_SDE_Verification_Quadratic_EmbSaddle}
\end{figure}

In this subsection, we provide our formal derivation of an SDE model for RMSprop. Let us consider the stochastic process $ L_t := (X_t, V_t) \in \mathbb{R}^{d} \times \mathbb{R}^{d} $ defined as the solution of
\begin{align}
\label{adp:eq:RMSprop_SDE}
    & d X_t = - P_t^{-1} (\nabla f(X_t) dt + \sqrt{\eta} \Sigma(X_t)^{\frac{1}{2}} d W_t) \\
    & d V_t = \rho( \textcolor{blue}{(\nabla f(X_t))^2 }+  \diag(\Sigma(X_t)) - V_t)) dt,
\end{align}
where $\beta = 1-\eta \rho$, $\rho = \mathcal{O}(1)$, and $P_t:=  \diag\left(V_t\right)^{\frac{1}{2}}+\epsilon I_d$.

\begin{figure}
    \centering
    \subfloat{{\includegraphics[width=0.35\linewidth]{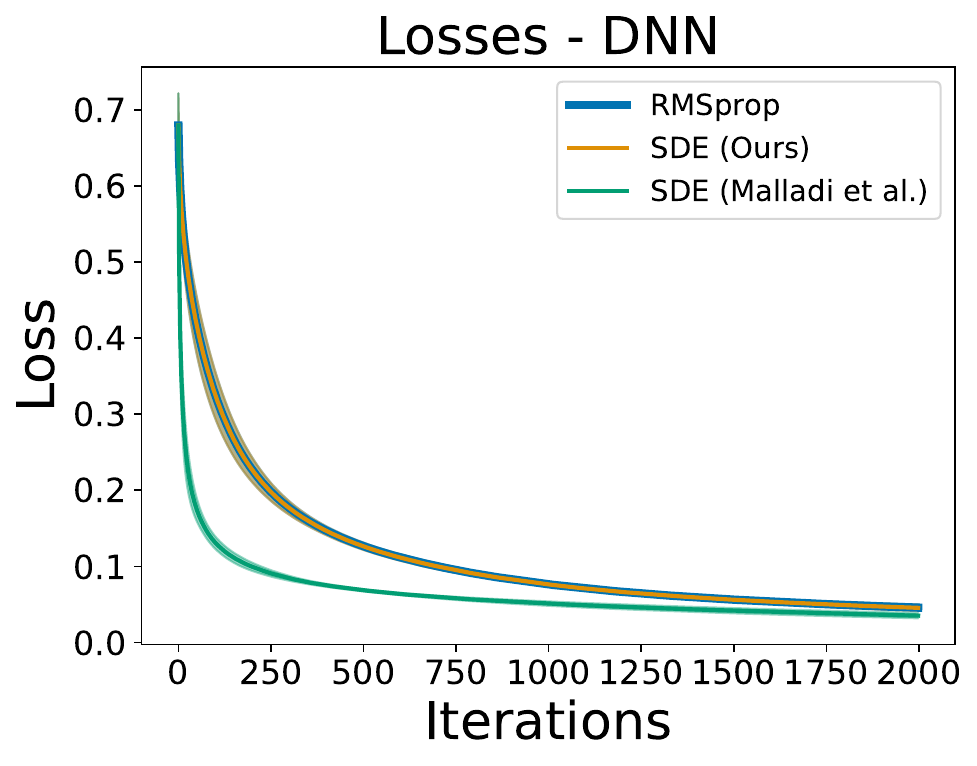} }}%
    \hspace{1.6cm}\subfloat{{\includegraphics[width=0.35\linewidth]{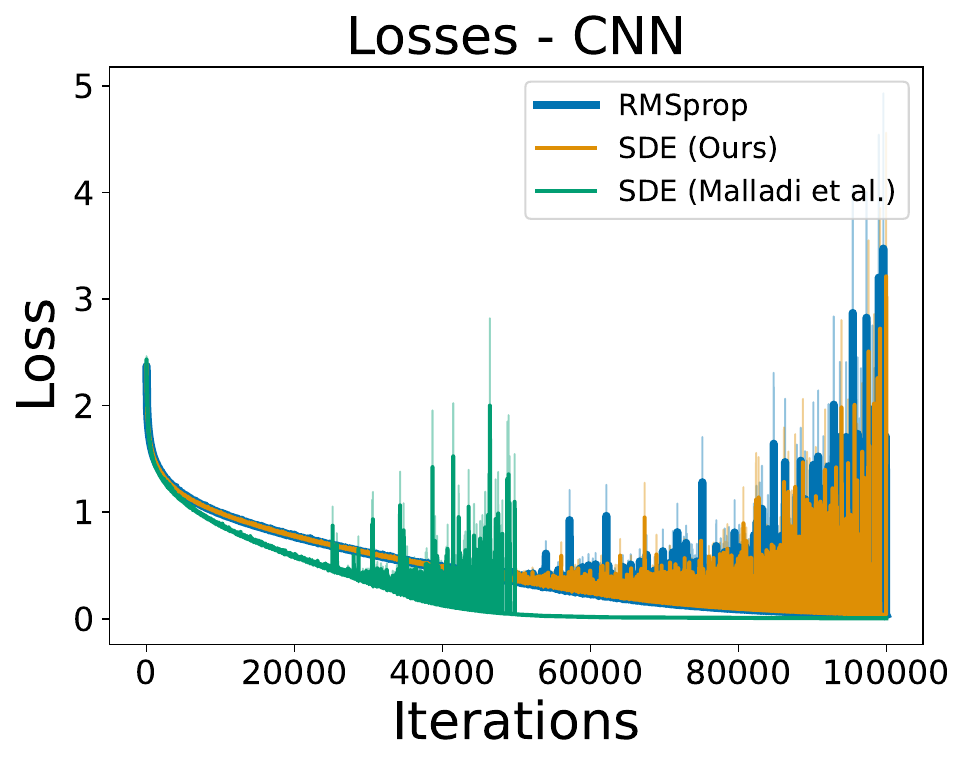} }} \\
    \subfloat{{\includegraphics[width=0.35\linewidth]{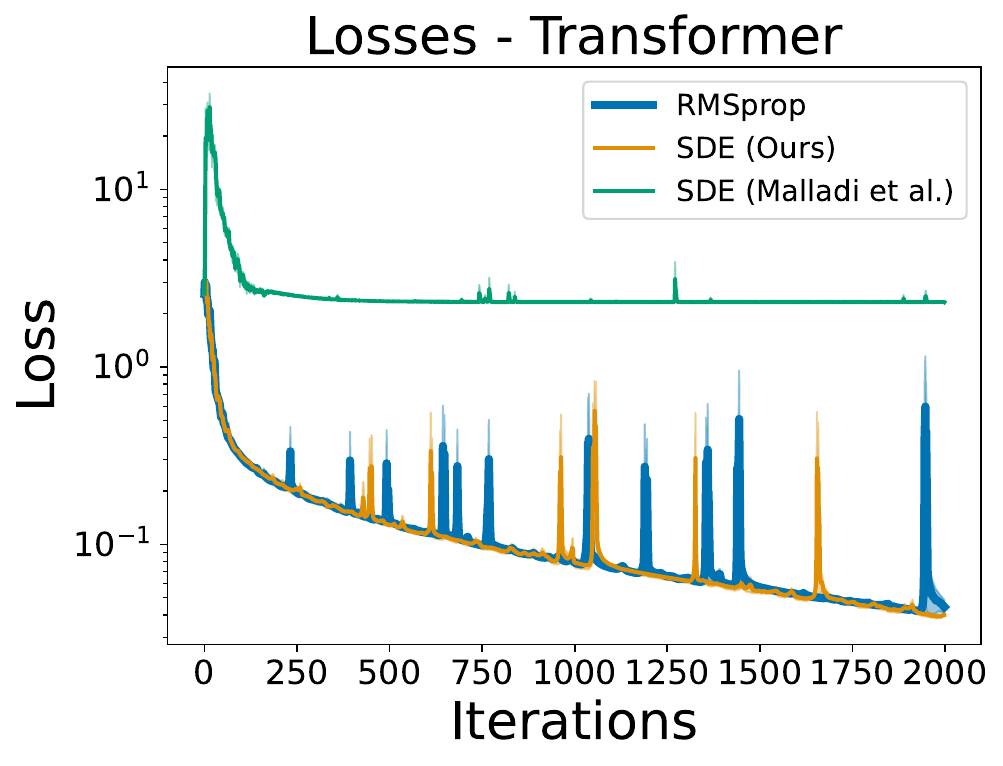} }}%
    \hspace{1.6cm}\subfloat{{\includegraphics[width=0.35\linewidth]{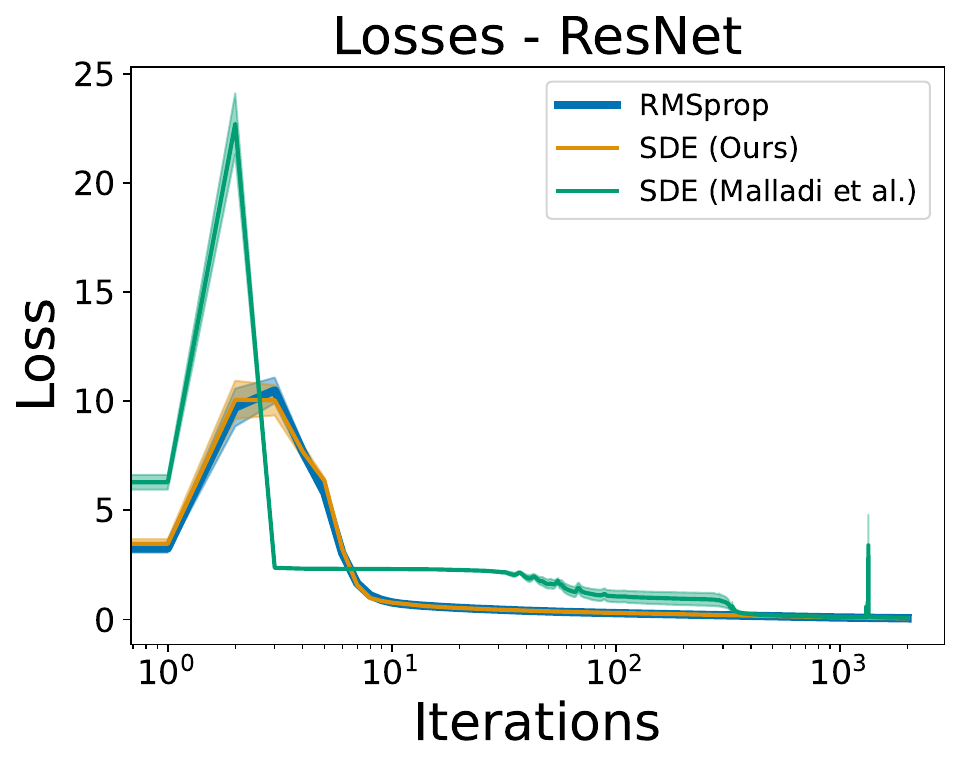} }}
    
    \caption{We compare our SDE, that from \citet{Malladi2022AdamSDE}, and RMSprop in terms of $f(x)$: The first is an MLP on the Breast Cancer dataset, the second a CNN on MNIST, the third a Transformer on MNIST, and the last a ResNet on CIFAR-10: One can observe that our SDE tracks RMSprop more faithfully.}\label{adp:fig:RMSprop_SDE_Verification}
\end{figure}

\begin{remark} \label{adp:remark:RMSpropSDE}
    We observe that the term in \textcolor{blue}{blue} is the only difference w.r.t. the SDE derived in \citep{Malladi2022AdamSDE} (see Theorem~\ref{adp:thm:Malladi_RMSprop}): This is extremely relevant when the gradient size is not negligible. Figure~\ref{adp:fig:RMSprop_SDE_Verification_Quadratic_EmbSaddle} shows the comparison between our SDE, the one derived in \citep{Malladi2022AdamSDE}, and RMSprop itself: It is clear that even on simple landscapes, our SDE tracks the algorithm more faithfully. Importantly, one can observe that the SDE derived in \citep{Malladi2022AdamSDE} is only slightly less accurate than ours at the end of the dynamics: As we show in Lemma~\ref{adp:lemma:corollRMSprop}, Theorem~\ref{adp:thm:Malladi_RMSprop} is a corollary of Theorem~\ref{adp:thm:RMSprop_SDE} when $\nabla f(x) = \mathcal{O}(\sqrt{\eta})$, e.g., it only describes the dynamics where the gradient is vanishing. In Figure~\ref{adp:fig:RMSprop_SDE_Verification}, we compare the two SDEs in question with RMSprop on an MLP, a CNN, a ResNet, and a Transformer: Our SDE exhibits a superior description of the dynamics.
\end{remark}

The following theorem guarantees that such a process is a $1$-order SDE of the discrete-time algorithm of RMSprop
\begin{align}
\label{adp:eq:RMSprop_Discr_Update_app}
    & x_{k+1} = x_{k} - \eta \frac{\nabla f_{\gamma_{k}}(x_{k})}{\sqrt{v_{k+1}}+\epsilon I_d} \\
    & v_{k+1} = \beta v_{k} + (1- \beta) \left( \nabla f_{\gamma_{k}}(x_{k}) \right)^2
\end{align}
with $ (x_0, v_0) \in \mathbb{R}^d\times\mathbb{R}^d$, $\eta \in \R^{>0}$ is the stepsize, $\beta = 1 - \rho\eta$ for $\rho = \mathcal{O}(1)$, the mini-batches $\{ \gamma_k \}$ are modeled as i.i.d.~random variables uniformly distributed on $\{ 1, \cdots, N \}$, and of size $B\geq 1$.

\begin{mybox}{gray}
\begin{theorem}[Stochastic modified equations] \label{adp:thm:RMSprop_SDE}
Let $0<\eta<1, T>0$ and set $N=\lfloor T / \eta\rfloor$. Let $ l_k := (x_k,v_k) \in \mathbb{R}^{d} \times \mathbb{R}^{d}, 0 \leq k \leq N$ denote a sequence of RMSprop iterations defined by Eq.~\ref{adp:eq:RMSprop_Discr_Update_app}. Consider the stochastic process $L_t$ defined in Eq.~\ref{adp:eq:RMSprop_SDE} and fix some test function $g \in G$ and suppose that $g$ and its partial derivatives up to order 6 belong to $G$.

Then, under Assumption~\ref{app:ass:regularity_f} and $\rho=\mathcal{O}(1)$ there exists a constant $ C>0 $ independent of $ \eta $ such that for all $ k=0,1, \ldots, N $, we have

$$
\left|\E g\left(L_{k \eta}\right)-\E g\left(l_k\right)\right| \leq C \eta .
$$

That is, the SDE~\ref{adp:eq:RMSprop_SDE} is an order $ 1 $ weak approximation of the RMSprop iterations~\ref{adp:eq:RMSprop_Discr_Update_app}.
\end{theorem}
\end{mybox}

\begin{proof}
The proof is virtually identical to that of Theorem~\ref{adp:thm:SignSGD_SDE}. Therefore, we only report the key steps necessary to conclude the proof. First of all, we observe that since $\beta = 1 - \eta \rho$
\begin{equation}
     v_{k+1} - v_{k} =  - \eta \rho  \left( v_{k} -  \left(\nabla f_{\gamma_{k}}(x_{k}) \right)^2\right).
\end{equation}
Then,
\begin{align}
    \frac{1}{\sqrt{v_{k+1}}} = \sqrt{\frac{v_k}{v_{k+1}}\frac{1}{v_k}} = \sqrt{\frac{v_{k+1} + \mathcal{O}(\eta)}{v_{k+1}}\frac{1}{v_k}} = \sqrt{1 + \frac{\mathcal{O}(\eta)}{v_{k+1}}}  \sqrt{\frac{1}{v_k}} \sim \sqrt{\frac{1}{v_k}} (1 + \mathcal{O}(\eta)).
\end{align}
Therefore, we work with the following algorithm as all the approximations below only carry an additional error of order $\mathcal{O}(\eta^2)$, which we can ignore. Therefore, we have that
\begin{align}
    & x_{k+1} - x_{k} =  - \eta \frac{\nabla f_{\gamma_{k}}(x_{k})}{\sqrt{v_{k}} + \epsilon I_d} \\
    & v_{k} - v_{k-1} =  - \eta \rho  \left( v_{k-1} -  \left(\nabla f_{\gamma_{k-1}}(x_{k-1}) \right)^2\right).
\end{align}
Therefore, if $\nabla f_{\gamma_{j}}(x_{j}) = \nabla f(x_{j}) + Z_j(x_j)$, $\E [Z_j(x_j)]=0$, and $Cov(Z_j(x_j)) = \Sigma(x_j)$
\begin{enumerate}
    \item $\E[x_{k+1} - x_{k}] = - \eta  \diag(v_{k}+\epsilon I_d)^{-\frac{1}{2}} \nabla f(x_{k})$ ;
    \item $\E[v_{k} - v_{k-1}] = \eta \rho\left[\left(\nabla f(x_{k-1}) \right)^2 + \diag(\Sigma(x_k)) -v_{k-1} \right]$  .
\end{enumerate}
Then, we have that if $\Phi_k := \frac{\nabla f(x_{k})}{\sqrt{v_{k}}+\epsilon I_d} - \frac{\nabla f_{\gamma_{k}}(x_{k})}{\sqrt{v_{k}}+\epsilon I_d}$
\begin{enumerate}
    \item\begin{align}
        \E[(x_{k+1} - x_{k})(x_{k+1} - x_{k})^{\top}] & = \E[(x_{k+1} - x_{k})]\E[(x_{k+1} - x_{k})]^{\top} \\
        & + \eta^2 \E\left[ \left( \Phi_k  \right) \left( \Phi_k \right)^{\top} \right] \\
        & = \E[(x_{k+1} - x_{k})]\E[(x_{k+1} - x_{k})]^{\top} \\
        & + \eta^2  (\diag (v_{k})+\epsilon I_d)^{-1}  \Sigma(x_k);
    \end{align}
    \item $ \E[(v_{k} - v_{k-1})(v_{k} - v_{k-1})^{\top}] = \E[(v_{k} - v_{k-1})]\E[(v_{k} - v_{k-1})]^{\top} + \mathcal{O}(\rho \eta^2);$
    \item $\E[(x_{k+1} - x_{k})(v_{k} - v_{k-1})^{\top}] = \E[(x_{k+1} - x_{k})] \E[(v_{k} - v_{k-1})^{\top}] + 0$.
\end{enumerate}
\begin{remark}\label{adp:remark:Need}
    Let us remember that by assumption, $\nabla f(x)$ and $\sqrt{\Sigma}(x)$ are Lipschitz, grow at most affinely, and are in $G$ together with their derivative. Therefore, the drift and diffusion terms of the SDE governing $X_t$ are the ratio between regular functions and a uniformly lower bounded process. Therefore, they are in turn regular, modulo dividing by $\sqrt{V_t + \epsilon_V^2} + \epsilon$ s.t. $\epsilon_V^2 \sim 0$ rather than by $\sqrt{V_t} + \epsilon$ (See \citet{bock2021local} as they experimentally verify that this has no impact on the performance of the optimizer). Regarding the ODE governing $V_t$, $\Sigma(X_t)$ is Lipschitz because $\sqrt{\Sigma}(X_t)$ is bounded and Lipschitz. Additionally, it is smooth, and with affine growth. On top of this, we need the term $(\nabla f(x))^2$ to be Lipschitz and of affine growth, which is a consequence of assuming bounded gradients as often done in the literature on the convergence of RMSprop and Adam: Among many, see \citep{luo2018adaptive, defossez2020simple,guo2021novel,huang2021super} together with the discussion in \citet[Section~2.1]{shi2021rmsprop}. Alternatively, exactly as done in \citet[Theorem~9]{li2019stochastic}, one can regularize the drifts and the diffusion terms with mollifiers on a sufficiently large compact \citep{j2018on}, which automatically implies that drift and diffusion coefficients satisfy all necessary regularity conditions. Importantly, one needs to then send the mollification parameter $\epsilon$ to $0$ to conclude our statement. Therefore, we the SDE of RMSprop  for {\small$P_t:=  \diag\left(V_t\right)^{\frac{1}{2}}+\epsilon I_d$} is
\end{remark}
\begin{align}
    & d X_t = - P_t^{-1} (\nabla f(X_t) dt + \sqrt{\eta} \Sigma(X_t)^{\frac{1}{2}} d W_t) \\
    & d V_t = \rho( ((\nabla f(X_t))^2 +  \diag(\Sigma(X_t)) - V_t)) dt.
\end{align}
\end{proof}

\begin{remark}\label{adp:remark:NoNeed}
 In all the following results, the reader will notice that all the drifts, diffusion terms, and noise assumptions are selected to guarantee that the SDE we derived for RMSprop is indeed a $1$ weak approximation for RMSprop even without the mollification argument. Importantly, our analysis of RMSprop focuses on its behavior at convergence, i.e., $(\nabla f(x) )^2 = \mathcal{O}(\eta)$. Therefore, there is no need to assume bounded gradients or a compact domain.
\end{remark}

\begin{lemma}\label{adp:lemma:corollRMSprop}
    If $(\nabla f(x) )^2 = \mathcal{O}(\eta)$, Theorem~\ref{adp:thm:Malladi_RMSprop} is a Corollary of Theorem~\ref{adp:thm:RMSprop_SDE}.
\end{lemma}
\begin{proof}
    In the proof of Theorem~\ref{adp:thm:RMSprop_SDE}, one drops the term $\eta (\nabla f(x) )^2$ as it is of order $\eta^2$.
\end{proof}

\begin{corollary}
    \label{adp:coroll:RMSpropRescaled}
    Under the assumptions of Theorem~\ref{adp:thm:RMSprop_SDE} with $\Sigma(x)=\sigma^2 I_d$, $\Tilde{\eta} = \kappa \eta$, $\Tilde{B}= B \delta$, and $\Tilde{\rho} = \alpha \rho$,
\begin{align}
    & d X_t = \kappa\diag(V_t)^{-\frac{1}{2}} \left(- \nabla f(X_t) dt + \frac{1}{\sqrt{\delta}}\sqrt{\frac{\eta}{B}}  \sigma I_d d W_t \right) \\
    & d V_t = \alpha\rho \left( (\nabla f(X_t))^2  + \frac{\sigma^2}{B \delta} \mathbf{1} - V_t \right) dt.
\end{align}
\end{corollary}

\begin{lemma}[Scaling Law at Convergence] 
\label{adp:lemma:HPSR_RMSprop}
Under the assumptions of Corollary~\ref{adp:coroll:RMSpropRescaled}, $f$ is $\mu$-strongly convex, $\tr(\nabla^2 f(x)) \leq \mathcal{L}_{\tau}$, and $(\nabla f(x) )^2 = \mathcal{O}(\eta)$, the asymptotic dynamics of the iterates of RMSprop satisfies the classic scaling law $\kappa = \sqrt{\delta}$ because
\begin{equation}
    \E[f(X_t) - f(X_*)] \overset{t \rightarrow \infty}{\leq} \frac{\eta \sigma \mathcal{L}_\tau}{4 \mu \sqrt{B}} \frac{\kappa}{\sqrt{\delta}}.
\end{equation}
By enforcing that the speed of $V_t$ matches that of $X_t$, one needs $\Tilde{\rho} = \kappa \rho$, which implies $\Tilde{\beta} = 1 - \kappa(1 - \beta)$.
\end{lemma}
\begin{proof}[Proof of Lemma~\ref{adp:lemma:HPSR_RMSprop}]
In order to recover the scaling of $\beta$, we enforce that the rate at which $V_t$ converges to its limit matches the speed of $X_t$: We need $\Tilde{\rho} = \kappa \rho$, which recovers the novel scaling $\Tilde{\beta} = 1 - \kappa(1 - \beta)$. Additionally, since $(\nabla f(x) )^2 = \mathcal{O}(\eta)$ we have that
\begin{align}
    & d X_t = \kappa\diag(V_t)^{-\frac{1}{2}} \left(- \nabla f(X_t) dt + \frac{1}{\sqrt{\delta}}\sqrt{\frac{\eta}{B}}  \sigma I_d d W_t \right) \\
    & d V_t = \kappa \rho \left( \frac{\sigma^2}{B \delta} \mathbf{1} - V_t \right) dt.
\end{align}
Therefore, $ V_t \overset{t \rightarrow \infty}{\rightarrow }\frac{\sigma^2}{B \delta} \mathbf{1}$, meaning that under these conditions:
\begin{equation}
    dX_t =- \frac{\sqrt{B \delta}\kappa}{\sigma} \nabla f(X_t) dt + \kappa \sqrt{\eta}I_d d W_t,
\end{equation}
which satisfies the following for $\mu$-strongly convex functions \begin{equation}
    d \E[f(X_t) - f(X_*)] \leq  -2 \kappa \mu \frac{\sqrt{B \delta}}{\sigma} \E[f(X_t) - f(X_*)]dt + \frac{\kappa^2 \eta \mathcal{L}_{\tau} }{ 2}dt,
\end{equation}
meaning that $\E[f(X_t) - f(X_*)] \overset{t \rightarrow \infty}{\leq} \frac{\eta \sigma \mathcal{L}_\tau}{4 \mu \sqrt{B}} \frac{\kappa}{\sqrt{\delta}}$.

Since the asymptotic the loss is $\frac{\eta}{2} \frac{\mathcal{L}_{\tau} \sigma}{2 \mu \sqrt{B}}  \frac{\kappa}{\sqrt{\delta}}$ does not depend on $\kappa$ and $\delta$ if $\frac{\kappa}{\sqrt{\delta}}=1$, we recover the classic scaling law.
\end{proof}
\textbf{Remark:} Under the same conditions, SGD satisfies
\begin{equation}
    d X_t = - \kappa \nabla f(X_t) dt +  \kappa \frac{1}{\sqrt{\delta}}\sqrt{\frac{\eta}{B}}\sigma I_d d W_t
\end{equation}
and therefore
\begin{equation}
    \E[f(X_t) - f(X_*)] \leq (f(X_0) - f(X_*)) e^{- 2 \mu \kappa t} + \frac{\eta}{2} \frac{\mathcal{L}_{\tau} \sigma^2}{2 \mu B}  \frac{\kappa}{\delta}\left(1 - e^{- 2 \mu \kappa t}\right),
\end{equation}
meaning that asymptotically the loss is $\frac{\eta}{2} \frac{\mathcal{L}_{\tau} \sigma^2}{2 \mu B}  \frac{\kappa}{\delta}$ which does not depend on $\kappa$ and $\delta$ if $\frac{\kappa}{\delta}=1$.

\begin{lemma} \label{adp:lemma:RMSprop_StaDistr}
For $f(x) := \frac{x^{\top} H x}{2}$, the stationary distribution of RMSprop is $\left(\E [X_\infty] ], Cov(X_\infty)\right)=\left(0, \frac{\eta}{2} \Sigma^{\frac{1}{2}} H^{-1} \right)$.
\end{lemma}
\begin{proof}
As $(\nabla f(x) )^2 = \mathcal{O}(\eta)$ and $t \rightarrow \infty$, we have
\begin{equation}
    d X_t = - \Sigma^{-\frac{1}{2}} H X_t dt + \sqrt{\eta} I_d d W_t
\end{equation}
which implies that
\begin{equation}
    X_t = e^{- \Sigma^{-\frac{1}{2}} H t}\left(X_0 + \sqrt{\eta} \int_0^t e^{\Sigma^{-\frac{1}{2}} H s} dW_s\right).
\end{equation}
the claim follows from the martingale property of Brownian motion and the Itô's Isometry.
\end{proof}

\subsection{RMSpropW} \label{adp:sec:RMSpropW}

\begin{figure}
    \centering
    \subfloat{{\includegraphics[width=0.35\linewidth]{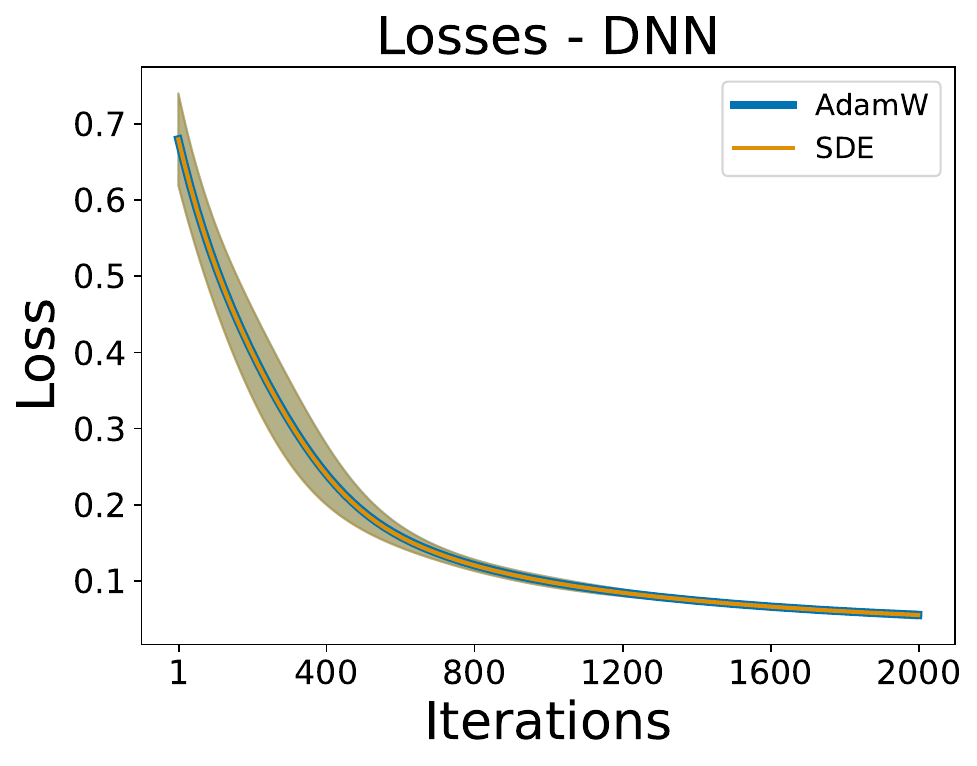} }}%
    \hspace{1.6cm}\subfloat{{\includegraphics[width=0.35\linewidth]{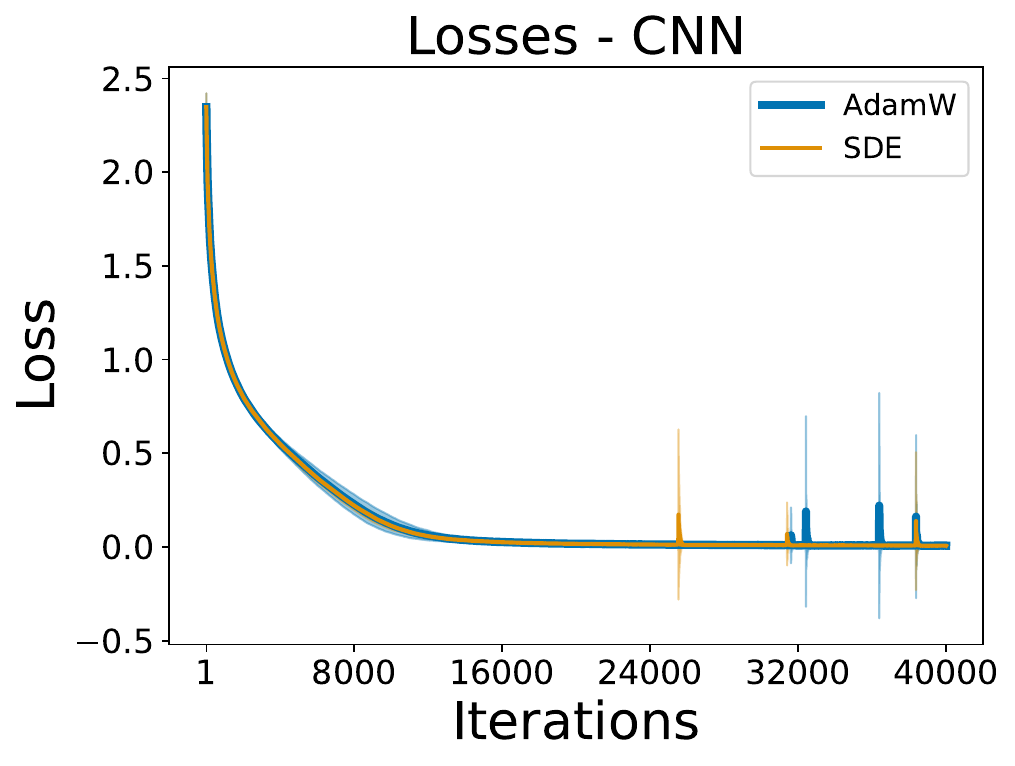} }} \\
    \subfloat{{\includegraphics[width=0.35\linewidth]{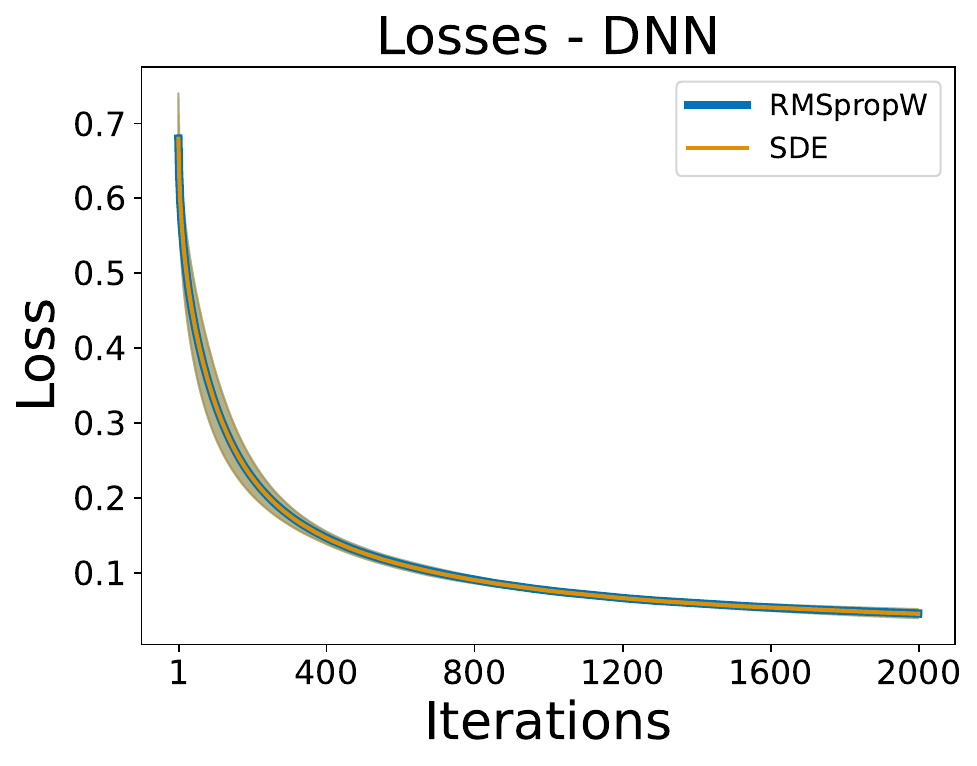} }}%
    \hspace{1.6cm}\subfloat{{\includegraphics[width=0.35\linewidth]{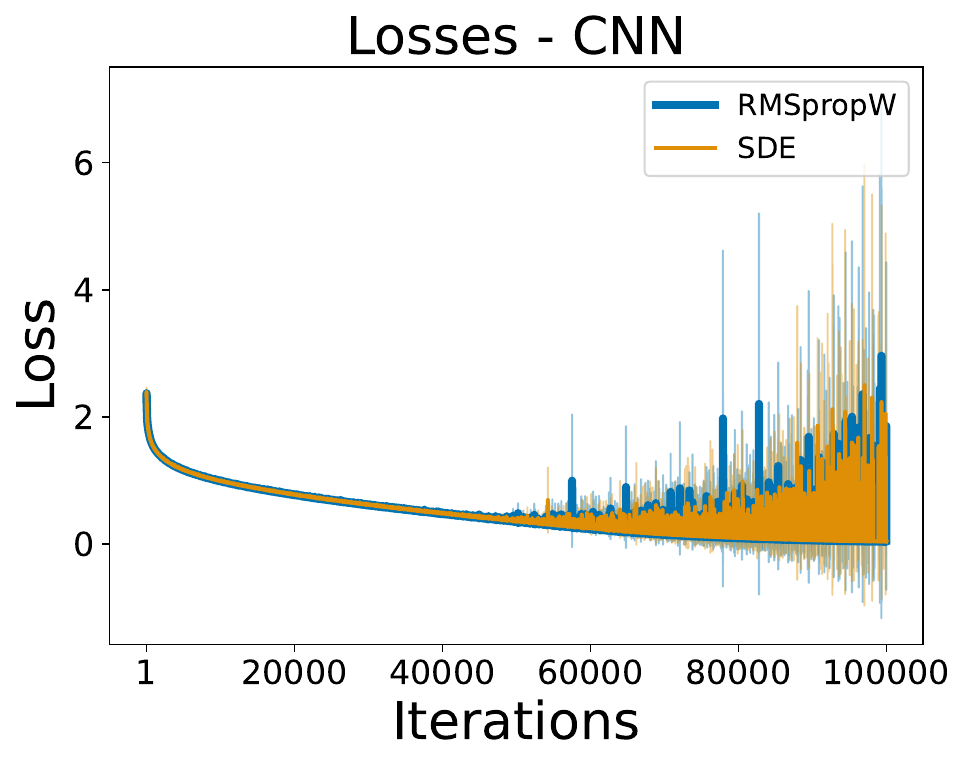} }}
    
    \caption{The two at the top represent the comparison between AdamW and its SDE in terms of $f(x)$. The other two do the same for RMSpropW. In both cases, the first is an MLP on the Breast Cancer Dataset and the second a CNN on MNIST: Our SDEs match the respective optimizers.}\label{adp:fig:AdamW_RMSpropW_SDE_Verification_App}
\end{figure}

In this subsection, we derive the SDE of RMSpropW defined as
\begin{align}
\label{adp:eq:RMSpropW_Discr_Update_app}
    & x_{k+1} = x_{k} - \eta \frac{\nabla f_{\gamma_{k}}(x_{k})}{\sqrt{v_{k+1}}+\epsilon I_d} - \eta \theta x_k \\
    & v_{k+1} = \beta v_{k} + (1- \beta) \left( \nabla f_{\gamma_{k}}(x_{k}) \right)^2
\end{align}
with $ (x_0, v_0) \in \mathbb{R}^d\times\mathbb{R}^d$, $\eta \in \R^{>0}$ is the stepsize, $\beta = 1 - \rho\eta$ for $\rho = \mathcal{O}(1)$, $\theta>0$, the mini-batches $\{ \gamma_k \}$ are modeled as i.i.d.~random variables uniformly distributed on $\{ 1, \cdots, N \}$, and of size $B\geq 1$.

\begin{theorem} \label{adp:thm:RMSpropW_SDE}
    Under the same assumptions as Theorem~\ref{adp:thm:RMSprop_SDE}, the SDE of RMSpropW is
    \begin{align}
\label{adp:eq:RMSpropW_SDE}
    & d X_t = - P_t^{-1} (\nabla f(X_t) dt + \sqrt{\eta} \Sigma(X_t)^{\frac{1}{2}} d W_t) - \theta X_t dt\\
    & d V_t = \rho( (\nabla f(X_t))^2 +  \diag(\Sigma(X_t)) - V_t)) dt,
\end{align}
where $\beta = 1-\eta \rho$, $\rho = \mathcal{O}(1)$, $\theta>0$, and $P_t:=  \diag\left(V_t\right)^{\frac{1}{2}}+\epsilon I_d$.
\end{theorem}
\begin{proof}
    The proof is the same as that of Theorem~\ref{adp:thm:RMSprop_SDE} and the only difference is that $\eta \theta x_k$ is approximated with $\theta X_t dt$.
\end{proof}
Figure~\ref{adp:fig:AdamW_RMSpropW_SDE_Verification} and Figure~\ref{adp:fig:AdamW_RMSpropW_SDE_Verification_App} validate this result on a variety of architectures and datasets.

\begin{remark}
    See Remark~\ref{adp:remark:Need} and Remark~\ref{adp:remark:NoNeed} for a discussion on the regularity of the SDE derived in Theorem~\ref{adp:thm:RMSpropW_SDE}.
\end{remark}

\begin{corollary}\label{adp:coroll:RMSpropWRescaled}
    Under the assumptions of Theorem~\ref{adp:thm:RMSpropW_SDE} with $\Sigma(x)=\sigma^2 I_d$, $\Tilde{\eta} = \kappa \eta$, $\Tilde{B}= B \delta$, and $\Tilde{\rho} = \alpha \rho$, and $\Tilde{\theta} = \xi \theta$,
\begin{align}
    & d X_t = \kappa\diag(V_t)^{-\frac{1}{2}} \left(- \nabla f(X_t) dt + \frac{1}{\sqrt{\delta}}\sqrt{\frac{\eta}{B}}  \sigma I_d d W_t \right) - \xi \theta \kappa X_t dt \\
    & d V_t = \alpha\rho \left( (\nabla f(X_t))^2  + \frac{\sigma^2}{B \delta} \mathbf{1} - V_t \right) dt.
\end{align}
\end{corollary}

\begin{lemma}[Scaling Law at Convergence] 
\label{adp:lemma:HPSR_RMSpropW}
Under the assumptions of Corollary~\ref{adp:coroll:RMSpropWRescaled}, $f$ is $\mu$-strongly convex and $L$-smooth, $\tr(\nabla^2 f(x)) \leq \mathcal{L}_{\tau}$, $X_*=0$, and $(\nabla f(x) )^2 = \mathcal{O}(\eta)$, the asymptotic dynamics of the iterates of RMSpropW satisfies the novel scaling law if $\kappa = \sqrt{\delta}$ and $\xi = \kappa$ because
\begin{equation}
    \E[f(X_t) - f(X_*)] \overset{t \rightarrow \infty}{\leq} \frac{\eta \mathcal{L}_\tau \sigma L}{2} \frac{\kappa}{2 \mu \sqrt{B \delta} L + \sigma \xi \theta (L + \mu)}.
\end{equation}
By enforcing that the speed of $V_t$ matches that of $X_t$, one needs $\Tilde{\rho} = \kappa\rho$, which implies $\Tilde{\beta} = 1 - \kappa(1 - \beta)$.
\end{lemma}
\begin{proof}[Proof of Lemma~\ref{adp:lemma:HPSR_RMSpropW}]
In order to recover the scaling of $\beta$, we enforce that the rate at which $V_t$ converges to its limit matches the speed of $X_t$: We need $\Tilde{\rho} = \kappa \rho$, which recovers the novel scaling $\Tilde{\beta} = 1 - \kappa(1 - \beta)$. Additionally, since $(\nabla f(x) )^2 = \mathcal{O}(\eta)$ we have that
\begin{align}
    & d X_t = \kappa\diag(V_t)^{-\frac{1}{2}} \left(- \nabla f(X_t) dt + \frac{1}{\sqrt{\delta}}\sqrt{\frac{\eta}{B}}  \sigma I_d d W_t \right) - \kappa \xi \theta X_t dt \\
    & d V_t = \kappa \rho \left( \frac{\sigma^2}{B \delta} \mathbf{1} - V_t \right) dt.
\end{align}
Therefore, $ V_t \overset{t \rightarrow \infty}{\rightarrow }\frac{\sigma^2}{B \delta} \mathbf{1}$, meaning that under these conditions:
\begin{equation}
    dX_t =- \frac{\sqrt{B \delta}\kappa}{\sigma} \nabla f(X_t) dt + \kappa \sqrt{\eta}I_d d W_t - \kappa \xi \theta X_t dt,
\end{equation}
which satisfies the following for $\mu$-strongly convex and $L$-smooth functions \begin{equation}
    d \E[f(X_t) - f(X_*)] \leq  \kappa \left(2 \mu \frac{\sqrt{B \delta}}{\sigma} + \xi \theta \left(1 + \frac{\mu}{L}\right)\right)\E[f(X_t) - f(X_*)]dt + \frac{\kappa^2 \eta \mathcal{L}_{\tau} }{ 2}dt,
\end{equation}
meaning that $\E[f(X_t) - f(X_*)] \overset{t \rightarrow \infty}{\leq} \frac{\eta \mathcal{L}_\tau \sigma L}{2} \frac{\kappa}{2 \mu \sqrt{B \delta} L + \sigma \xi \theta (L + \mu)}$.

Since the asymptotic the loss $\frac{\eta \mathcal{L}_\tau \sigma L}{2} \frac{\kappa}{2 \mu \sqrt{B \delta} L + \sigma \xi \theta (L + \mu)}$ does not depend on $\kappa$ and $\delta$ and $\xi$ if $\kappa=\xi=\sqrt{\delta}$, we recover the novel scaling law.
\end{proof}
A similar result can be derived for a general $X_*$: The final expression is very convoluted and brings marginally negligible added value.

\begin{lemma} \label{adp:lemma:RMSpropW_StaDistr}
For $f(x) := \frac{x^{\top} H x}{2}$, the stationary distribution of RMSpropW is $\left(\E [X_\infty] ], Cov(X_\infty)\right)=\left(0, \frac{\eta}{2} (H \Sigma^{-\frac{1}{2}} + \theta I_d)^{-1} \right)$.
\end{lemma}
\begin{proof}
As $(\nabla f(x) )^2 = \mathcal{O}(\eta)$ and $t \rightarrow \infty$, we have
\begin{equation}
    d X_t = - \Sigma^{-\frac{1}{2}} H X_t dt + \sqrt{\eta} I_d d W_t - \theta X_t dt
\end{equation}
which implies that
\begin{equation}
    X_t = e^{- (\Sigma^{-\frac{1}{2}} H + \gamma I_d) t}\left(X_0 + \sqrt{\eta} \int_0^t e^{(\Sigma^{-\frac{1}{2}} H + \theta I_d) s} dW_s\right).
\end{equation}
the claim follows from the martingale property of Brownian motion and the Itô's Isometry.
\end{proof}

\subsection{Formal derivation - Adam} \label{adp:sec:formal_Adam}

\begin{figure}%
   \centering
    \subfloat{{\includegraphics[width=0.35\linewidth]{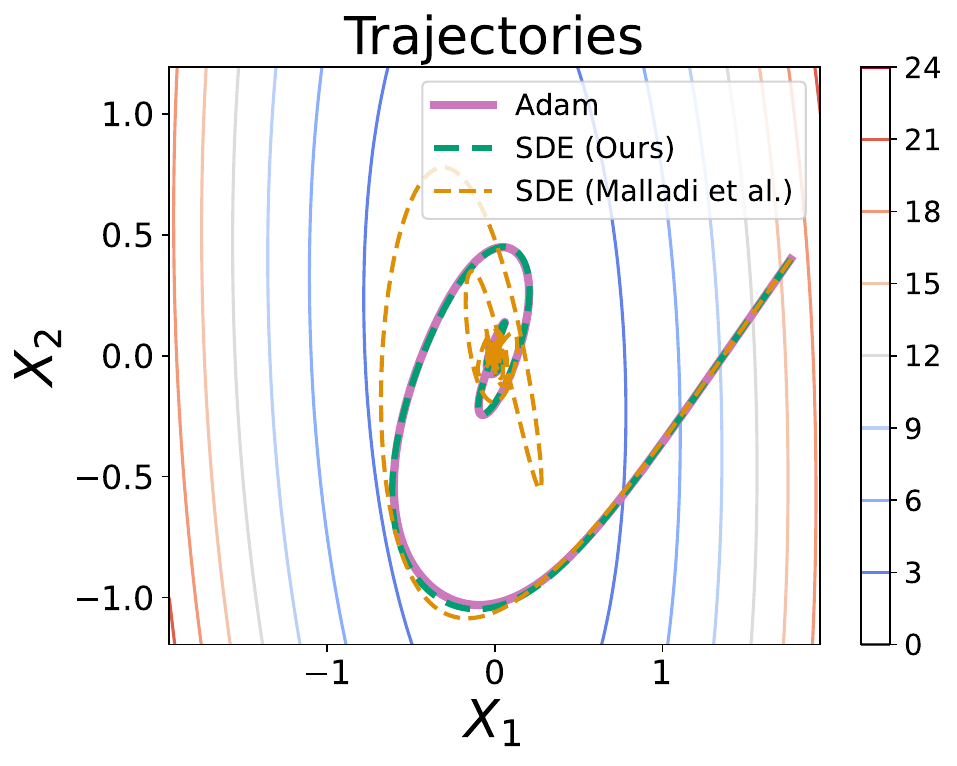} }}%
    \hspace{1.6cm}    \subfloat{{\includegraphics[width=0.35\linewidth]{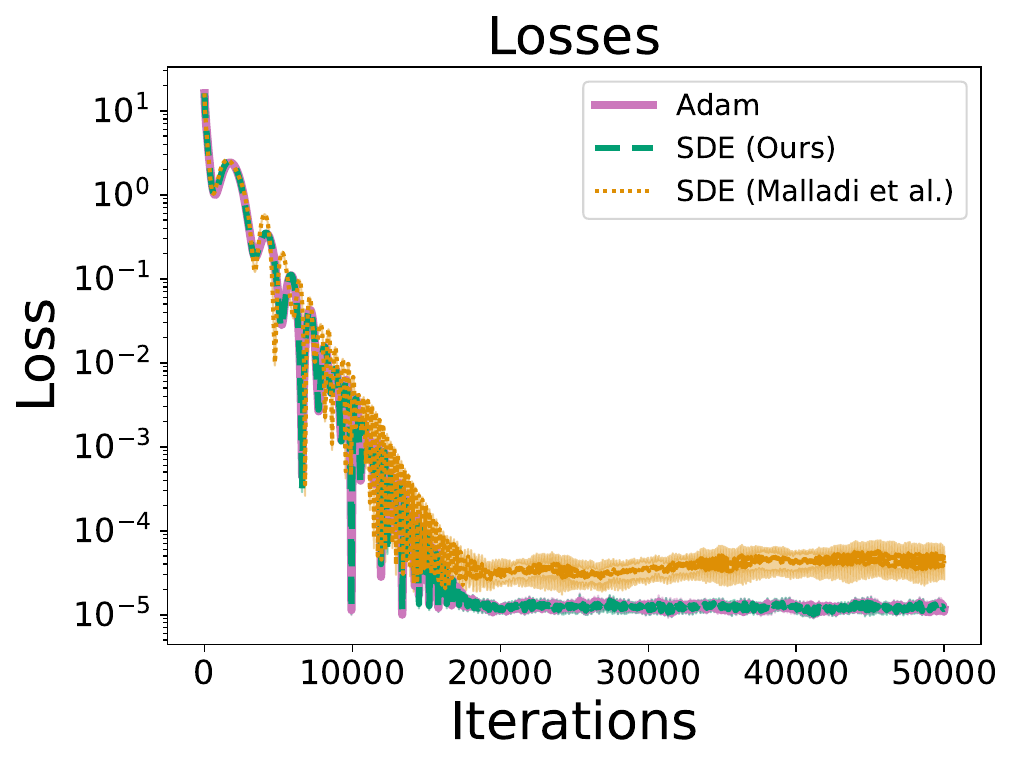} }} \\
    \subfloat{{\includegraphics[width=0.35\linewidth]{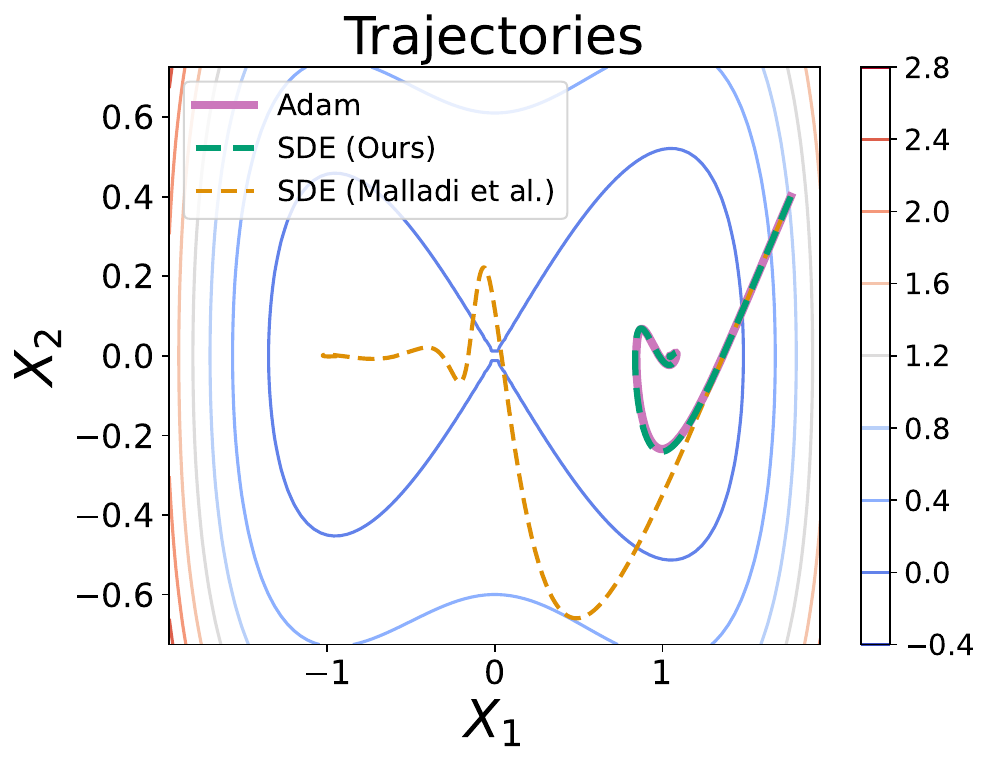} }}%
    \hspace{1.6cm}\subfloat{{\includegraphics[width=0.35\linewidth]{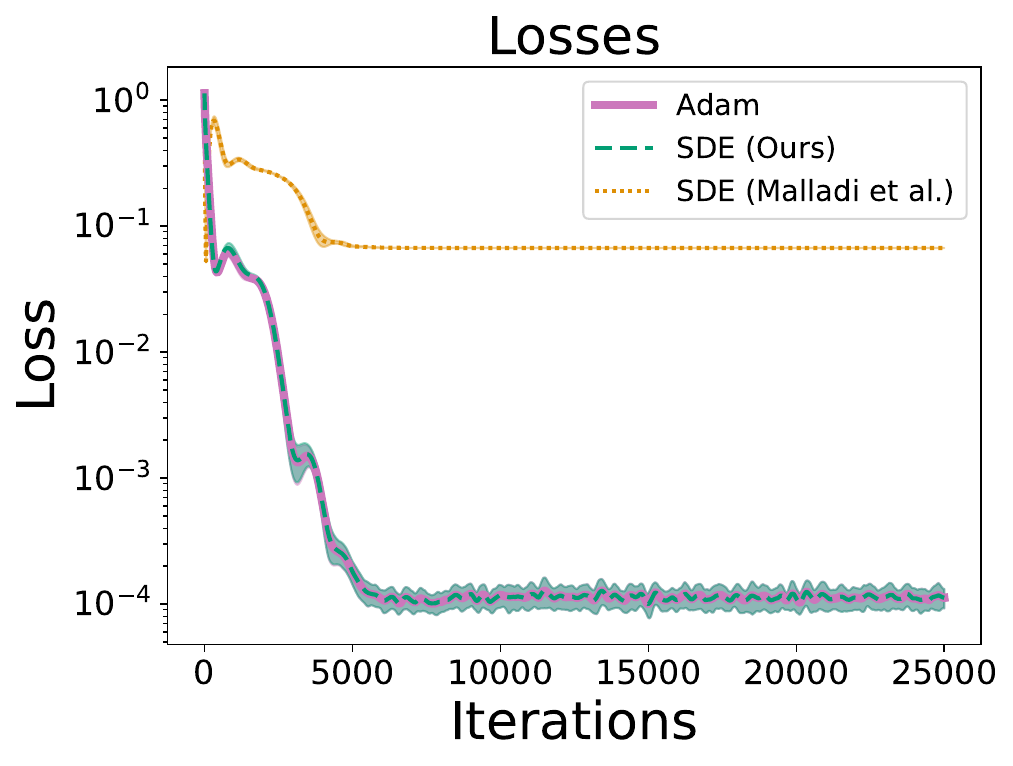} }}%
    \caption{The first two on the left compare our SDE, that from \citet{Malladi2022AdamSDE}, and Adam in terms of trajectories and  $f(x)$, respectively, for a convex quadratic function. The others do the same for an embedded saddle: Our SDE is shown here to track Adam more faithfully.}
    \label{adp:fig:Adam_SDE_Verification_Quadratic_EmbSaddle}
\end{figure}

In this subsection, we provide our formal derivation of an SDE model for Adam. Let us consider the stochastic process $ L_t := (X_t,M_t, V_t) \in \mathbb{R}^{d} \times \mathbb{R}^{d} \times \mathbb{R}^{d} $ defined as the solution of
\begin{align}
\label{adp:eq:Adam_SDE}
    d X_t & =-\frac{\sqrt{\iota_2(t)}}{\iota_1(t)} P_t^{-1} (M_t + \textcolor{purple}{\eta \rho_1 \left(\nabla f\left(X_t\right)-M_t\right)}) d t \\
    d M_t & =\rho_1\left(\nabla f\left(X_t\right)-M_t\right) d t+\sqrt{\eta} \rho_1 \Sigma^{1 / 2}\left(X_t\right) d W_t \\
    d V_t & =\rho_2\left( \textcolor{blue}{(\nabla f(X_t))^2} +  \diag\left(\Sigma\left(X_t\right)\right)-V_t\right) d t,
\end{align}
where $\beta_i = 1 - \eta \rho_i$, $\iota_i(t) = 1 - e^{-\rho_i t}$, $\rho_1 = \mathcal{O}(\eta^{-\zeta})$ s.t. $\zeta \in (0,1)$, $\rho_2 = \mathcal{O}(1)$, $t>t_0$, and $P_t = \diag{\sqrt{V_t}} + \epsilon \sqrt{\iota_2(t)}I_d$.

\begin{figure}
    \centering
    \subfloat{{\includegraphics[width=0.35\linewidth]{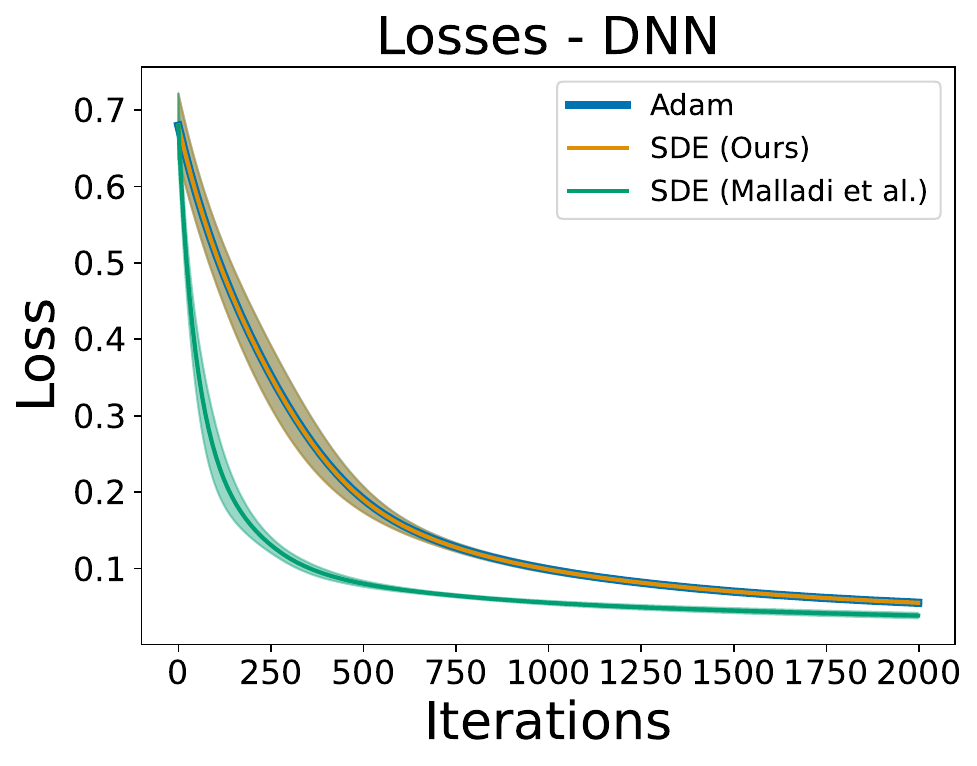} }}%
    \hspace{1.6cm}\subfloat{{\includegraphics[width=0.35\linewidth]{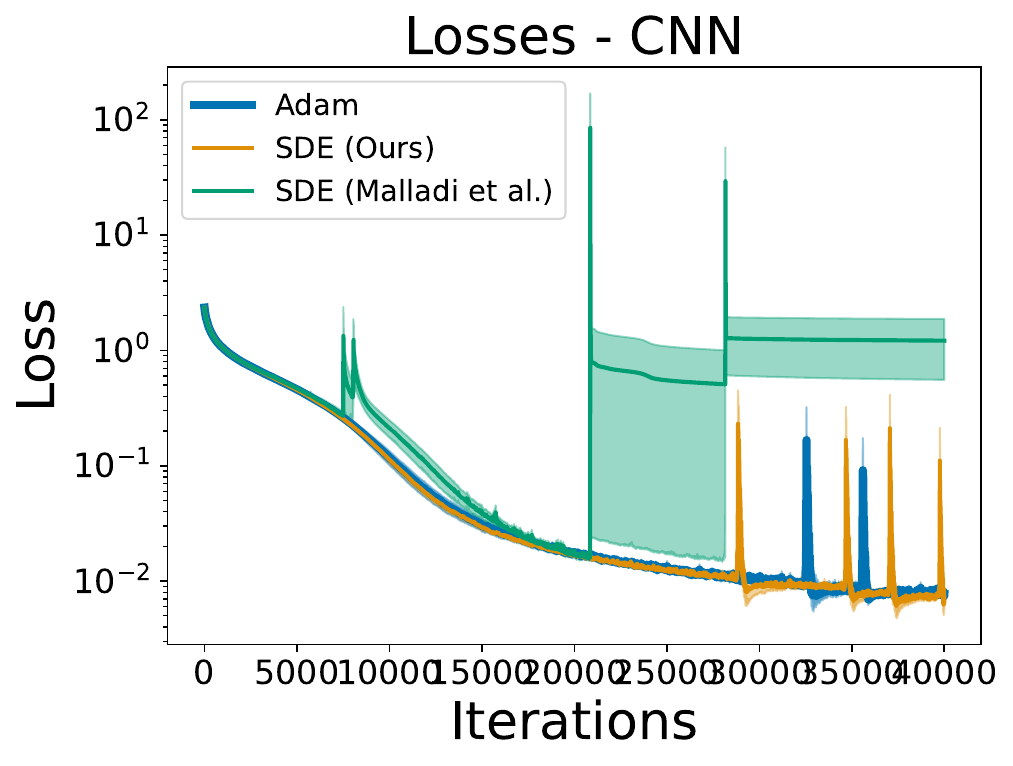} }} \\
    \subfloat{{\includegraphics[width=0.35\linewidth]{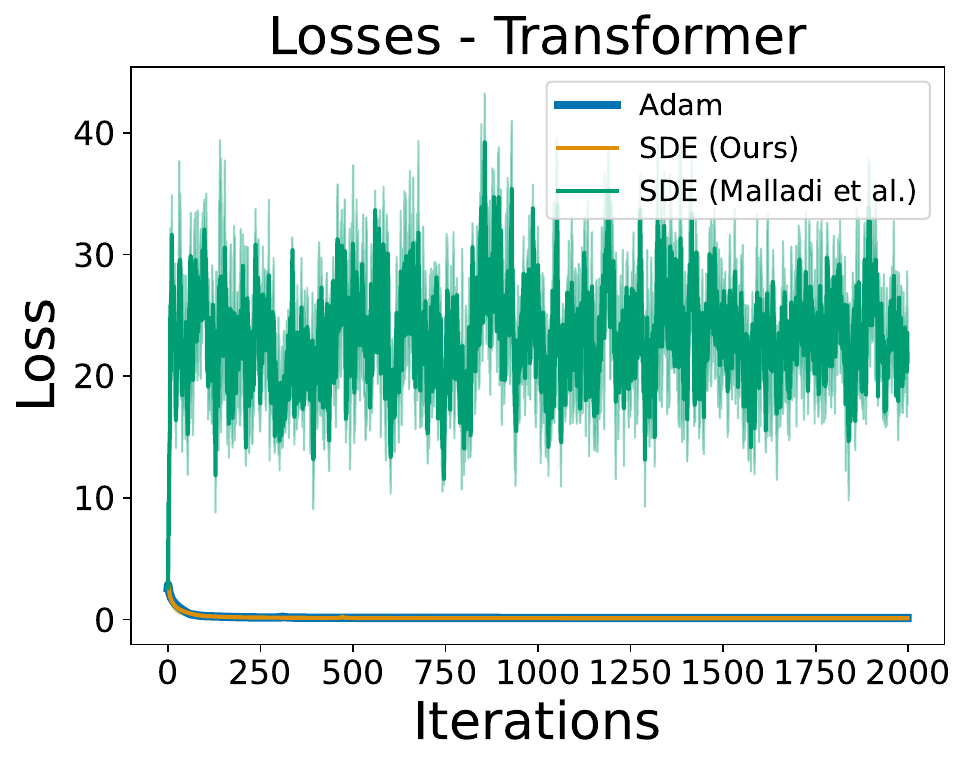} }}%
    \hspace{1.6cm}\subfloat{{\includegraphics[width=0.35\linewidth]{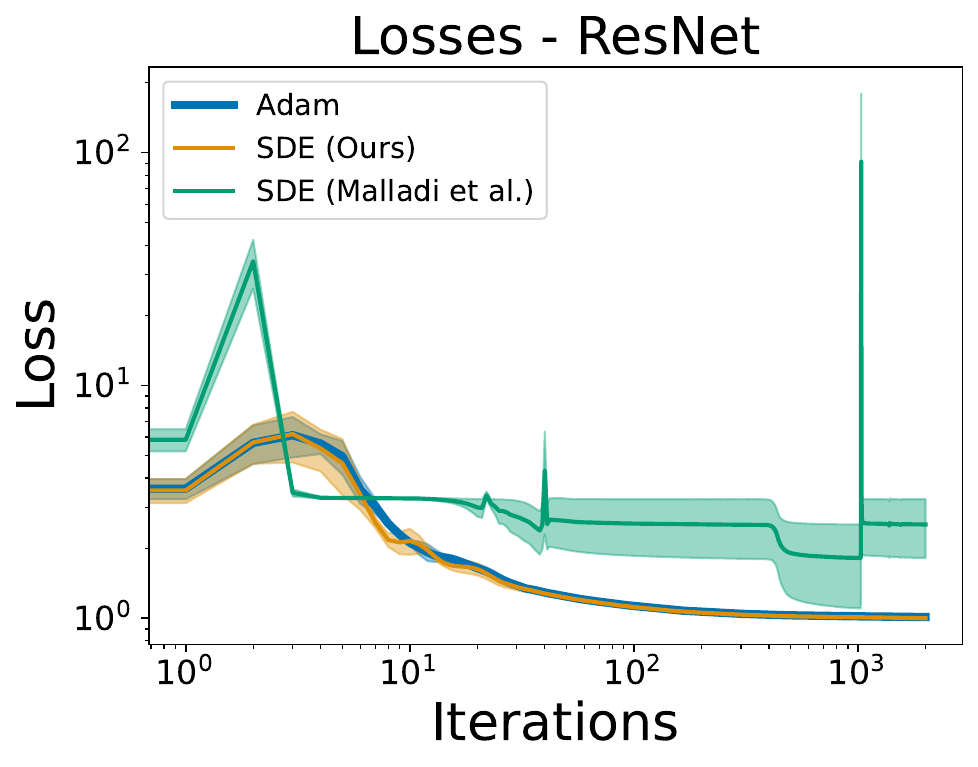} }}
    
    \caption{We compare our SDE, that from \citet{Malladi2022AdamSDE}, and Adam in terms of $f(x)$: The first is an MLP on the Breast Cancer dataset, the second a CNN on MNIST, the third a Transformer on MNIST, and the last a ResNet on CIFAR-10: One can observe that our SDE matches the algorithm more accurately.}\label{adp:fig:Adam_SDE_Verification}
\end{figure}

\begin{remark} \label{adp:remark:AdamSDE}
    The terms in \textcolor{purple}{purple} and in \textcolor{blue}{blue} are the two differences w.r.t. that of \citep{Malladi2022AdamSDE} which is reported in Theorem~\ref{adp:thm:MalladiAdam}. The \textcolor{purple}{first} appears because we assume realistic values of $\beta_1$ while the \textcolor{blue}{second} appears because we allow the gradient size to be non-negligible. For two simple landscapes, Figure~\ref{adp:fig:Adam_SDE_Verification_Quadratic_EmbSaddle} compares our SDE and that of \cite{Malladi2022AdamSDE} with Adam: In both cases, the first part of the dynamics is perfectly represented only by our SDE. While the discrepancy between the SDE of \citep{Malladi2022AdamSDE} and Adam is asymptotically negligible in the convex setting, we observe that in the non-convex case, it converges to a different local minimum than ours and of Adam. Finally, Theorem~\ref{adp:thm:MalladiAdam} is a corollary of ours when $(\nabla f(x) )^2 = \mathcal{O}(\eta)$ and $\rho_1 = \mathcal{O}(1)$: It only describes the dynamics where the gradient to noise ratio is vanishing and only for unrealistic values of $\beta_1 = 1 - \eta \rho_1$. In Figure~\ref{adp:fig:Adam_SDE_Verification}, we compare the dynamics of our SDE, that of \cite{Malladi2022AdamSDE}, and Adam on an MLP, a CNN, a ResNet, and a Transformer. One can observe that our SDE captures Adam's dynamics more accurately. Details on these experiments are in Appendix~\ref{adp:sec:Exper}.
\end{remark}

The following theorem guarantees that such a process is a $1$-order SDE of the discrete-time algorithm of Adam
\begin{align}
\label{adp:eq:Adam_Discr_Update_app}
    & v_{k+1} = \beta_2 v_{k} + (1- \beta_2) \left( \nabla f_{\gamma_{k}}(x_{k}) \right)^2 \\
    & m_{k+1} = \beta_1 m_{k} + (1- \beta_1)  \nabla f_{\gamma_{k}}(x_{k}) \\
    & \hat{m}_{k} = m_{k}\left( 1 - \beta_1^k\right)^{-1} \\
    & \hat{v}_{k} = v_{k}\left( 1 - \beta_2^k\right)^{-1} \\
    & x_{k+1} = x_{k} - \eta \frac{\hat{m}_{k+1}}{\sqrt{\hat{v}_{k+1}}+ \epsilon I_d},
\end{align}
with $ (x_0, m_0, v_0) \in \mathbb{R}^d\times\mathbb{R}^d\times \mathbb{R}^d$, $\eta \in \R^{>0}$ is the stepsize, $\beta_i = 1 - \rho_i\eta$ for $\rho_1 = \mathcal{O}(\eta^{-\zeta})$ s.t. $\zeta \in (0,1)$, $\rho_2 = \mathcal{O}(1)$, the mini-batches $\{ \gamma_k \}$ are modeled as i.i.d.~random variables uniformly distributed on $\{ 1, \cdots, N \}$, and of size $B\geq 1$.

\begin{mybox}{gray}
\begin{theorem}[Stochastic modified equations] \label{adp:thm:Adam_SDE}
Let $0<\eta<1, T>0$ and set $N=\lfloor T / \eta\rfloor$. Let $ l_k := (x_k,m_k,v_k) \in \mathbb{R}^{d} \times \mathbb{R}^{d}\times \mathbb{R}^{d}, 0 \leq k \leq N$ denote a sequence of Adam iterations defined by Eq.~\ref{adp:eq:Adam_Discr_Update_app}. Consider the stochastic process $L_t$ defined in Eq.~\ref{adp:eq:Adam_SDE} and fix some test function $g \in G$ and suppose that $g$ and its partial derivatives up to order 6 belong to $G$.

Then, under Assumption~\ref{app:ass:regularity_f} $\rho_1 = \mathcal{O}(\eta^{-\zeta})$ s.t. $\zeta \in (0,1)$, while $\rho_2 = \mathcal{O}(1)$, there exists a constant $ C>0 $ independent of $ \eta $ such that for all $ k=0,1, \ldots, N $, we have

$$
\left|\E g\left(L_{k \eta}\right)-\E g\left(l_k\right)\right| \leq C \eta .
$$

That is, the SDE~\ref{adp:eq:Adam_SDE} is an order $ 1 $ weak approximation of the Adam iterations~\ref{adp:eq:Adam_Discr_Update_app} for $t>t_0$.
\end{theorem}
\end{mybox}

\begin{proof}
The proof is virtually identical to that of Theorem~\ref{adp:thm:SignSGD_SDE}. Therefore, we only report the key steps necessary to conclude the proof. First of all, we observe that since $\beta_i = 1 - \eta \rho_i$
\begin{equation}
     v_{k+1} - v_{k} =  - \eta \rho_2  \left( v_{k} -  \left(\nabla f_{\gamma_{k}}(x_{k}) \right)^2\right).
\end{equation}
Then,
\begin{align}
    \frac{1}{\sqrt{v_{k+1}}} = \sqrt{\frac{v_k}{v_{k+1}}\frac{1}{v_k}} = \sqrt{\frac{v_{k+1} + \mathcal{O}(\eta)}{v_{k+1}}\frac{1}{v_k}} = \sqrt{1 + \frac{\mathcal{O}(\eta)}{v_{k+1}}}  \sqrt{\frac{1}{v_k}} \sim \sqrt{\frac{1}{v_k}} (1 + \mathcal{O}(\eta)).
\end{align}
Therefore, we work with the following algorithm as all approximations only carry an additional error of order $\mathcal{O}(\eta^2)$, which we can ignore. Therefore, we have that
\begin{align}
    & v_{k} - v_{k-1} =  - \eta \rho_2  \left( v_{k-1} -  \left(\nabla f_{\gamma_{k-1}}(x_{k-1}) \right)^2\right) \\
    & m_{k+1} - m_{k} =  - \eta \rho_1  \left( m_{k} -  \nabla f_{\gamma_{k}}(x_{k}) \right) \\
    & \hat{m}_{k} = m_{k}\left( 1 - \beta_1^k\right)^{-1} \\
    & \hat{v}_{k} = v_{k}\left( 1 - \beta_1^k\right)^{-1} \\
    & x_{k+1} - x_{k} = - \frac{\eta}{\sqrt{v_{k}} +\epsilon I_d} \frac{\sqrt{ 1 - (1-\eta \rho_2)^{k}}}{1 - (1-\eta \rho_1)^{k+1}} (m_k + \eta\rho_1 (\nabla f_{\gamma_k}(x_k)-m_k)).
\end{align}
Therefore, if $\nabla f_{\gamma_{j}}(x_{j}) = \nabla f(x_{j}) + Z_j(x_j)$ and $\E [Z_j(x_j)]=0$, and $Cov(Z_j(x_j)) = \Sigma(x_j)$, we have that
\begin{enumerate}
    \item $\E[v_{k} - v_{k-1}] = \eta \rho_2 \left[\left(\nabla f(x_{k-1}) \right)^2 + \diag(\Sigma(x_k)) -v_{k-1} \right]$ ;
    \item $\E[m_{k+1} - m_{k}] = \eta \rho_1 \left[ \nabla f(x_{k}) -m_{k} \right]$ ;
    \item $\E[x_{k+1} - x_{k}] = - \frac{\eta}{\sqrt{v_k}+\epsilon I_d} \frac{\sqrt{ 1 - (1-\eta \rho_2)^k}}{1 - (1-\eta \rho_1)^{k+1}} (m_k + \eta\rho_1 (\nabla f(x_k)-m_k))$ .
\end{enumerate}
Then, we have
\begin{enumerate}
    \item $\E[(x_{k+1} - x_{k})(x_{k+1} - x_{k})^{\top}] = \E[(x_{k+1} - x_{k})]\E[(x_{k+1} - x_{k})]^{\top} + \mathcal{O}(\eta^4 \rho_1^2)$;
    \item $\E[(x_{k+1} - x_{k})(m_{k} - m_{k-1})^{\top}] = \E[(x_{k+1} - x_{k})]\E[(m_{k} - m_{k-1})]^{\top} + 0$;
    \item $\E[(x_{k+1} - x_{k})(v_{k} - v_{k-1})^{\top}] = \E[(x_{k+1} - x_{k})]\E[(v_{k} - v_{k-1})]^{\top} + 0$;
    \item $ \E[(v_{k} - v_{k-1})(v_{k} - v_{k-1})^{\top}] = \E[(v_{k} - v_{k-1})]\E[(v_{k} - v_{k-1})]^{\top} + \mathcal{O}(\eta^2\rho_2^2)$;
    \item $\E[(m_{k} - m_{k-1})(m_{k} - m_{k-1})^{\top}] = \E[(m_{k} - m_{k-1})]\E[(m_{k} - m_{k-1})]^{\top} + \eta^2 \rho_1^2 \Sigma(x_{k-1})$;
    \item $ \E[(v_{k} - v_{k-1})(m_{k} - m_{k-1})^{\top}] = \E[(v_{k} - v_{k-1})]\E[(m_{k} - m_{k-1})]^{\top} + \mathcal{O}(\eta^2\rho_1\rho_2)$.
\end{enumerate}
Since in real-world applications, $\rho_1 = \mathcal{O}(\eta^{-\zeta})$ s.t. $\zeta \in (0,1)$, while $\rho_2 = \mathcal{O}(1)$, we have
\begin{align}
    d X_t & =-\frac{\sqrt{\iota_2(t)}}{\iota_1(t)} P_t^{-1} (M_t + \eta \rho_1 \left(\nabla f\left(X_t\right)-M_t\right)) d t \\
    d M_t & =\rho_1\left(\nabla f\left(X_t\right)-M_t\right) d t+\sqrt{\eta} \rho_1 \Sigma^{1 / 2}\left(X_t\right) d W_t \\
    d V_t & =\rho_2\left( (\nabla f(X_t))^2 +  \diag\left(\Sigma\left(X_t\right)\right)-V_t\right) d t.
\end{align}
where $\beta_i = 1 - \eta \rho_i$, $\iota_i(t) = 1 - e^{-\rho_i t}$, $t>t_0$, and $P_t = \diag{\sqrt{V_t}} + \epsilon \sqrt{\iota_2(t)}I_d$.
\end{proof}
\begin{remark}
    See Remark~\ref{adp:remark:Need} and Remark~\ref{adp:remark:NoNeed} for a discussion on the regularity of the SDE derived in Theorem~\ref{adp:thm:Adam_SDE}.
\end{remark}

\begin{corollary} \label{adp:coroll:AdamRescaled}
    Under the assumptions of Theorem~\ref{adp:thm:Adam_SDE} with $\Sigma(x)=\sigma^2 I_d$, $\Tilde{\eta} = \kappa \eta$, $\Tilde{B}=B \delta$, $\Tilde{\rho}_1 = \alpha_1 \rho_1$, and $\Tilde{\rho}_2 = \alpha_2 \rho_2$
\begin{align}
    d X_t & =-\kappa\frac{\sqrt{\iota_2(t)}}{\iota_1(t)} P_t^{-1} (M_t + \eta \alpha_1 \rho_1  \left(\nabla f\left(X_t\right)-M_t\right)) d t \\
    d M_t & =\alpha_1\rho_1\left(\nabla f\left(X_t\right)-M_t\right) d t+\sqrt{\eta} \alpha_1\rho_1 \frac{\sigma}{\sqrt{B \delta}} I_d d W_t \\
    d V_t & =\alpha_2\rho_2\left( (\nabla f(X_t))^2 +  \frac{\sigma^2}{B\delta} I_d-V_t\right) d t.
\end{align}
\end{corollary}
\begin{lemma} 
\label{adp:lemma:HPSR_Adam}
Under the assumptions of Corollary~\ref{adp:coroll:AdamRescaled}, $f$ is $\mu$-strongly convex, $\tr(\nabla^2 f(x)) \leq \mathcal{L}_{\tau}$, and  $(\nabla f(x) )^2 = \mathcal{O}(\eta)$, the asymptotic dynamics of the iterates of Adam satisfies the classic scaling law $\kappa = \sqrt{\delta}$ because $\E[f(X_t)] \overset{t \rightarrow \infty}{\leq} \frac{\eta \sigma \mathcal{L}_\tau}{4 \sqrt{B}} \frac{\kappa}{\sqrt{\delta}}$. To enforce that the speed of $M_t$ and $V_t$ match that of $X_t$, one needs $\Tilde{\rho}_i = \kappa \rho_i$, which implies $\Tilde{\beta}_i = 1 - \kappa(1 - \beta_i)$.
\end{lemma}
\begin{proof}
First of all, we need to ensure that the relative speeds of $X_t$, $M_t$, and $V_t$ match. Therefore, we select $\alpha_i = \kappa$, which recovers the scaling laws for $\Tilde{\beta}_i = 1 - \kappa(1 - \beta_i)$. Then, recalling that $(\nabla f(x) )^2 = \mathcal{O}(\eta)$, we have that as $t \rightarrow \infty$, $V_t \rightarrow \frac{\sigma^2}{B \delta} $, and $M_t \rightarrow \nabla f(X_t)$ with high probability. Therefore,
\begin{align}
    d X_t & =-\kappa \frac{\sqrt{B \delta}}{\sigma} \nabla f(X_t) d t \\
    d M_t & = \kappa\sqrt{\eta} \rho_1 \frac{\sigma}{\sqrt{B \delta}} d W_t \\
    d V_t & = 0.
\end{align}
Therefore, if $H(X_t,V_t) := f(X_t) + \frac{\mathcal{L}_{\tau} \delta B}{\rho_1^2 \sigma^2} \frac{\lVert M_t \rVert_2^2}{2}$ and $\xi \in (0,1)$ we have that by Itô's Lemma,

\begin{align}
    d H(X_t,V_t) & = - (\nabla f(X_t))^{\top} \left( \kappa \frac{\sqrt{B \delta}}{\sigma} \nabla f(X_t) \right) d t + \left( \frac{\mathcal{L}_{\tau} \delta B}{\rho_1^2 \sigma^2} M_t \right) \kappa\sqrt{\eta} \rho_1 \frac{\sigma}{\sqrt{B \delta}} d W_t \\
    & + \frac{1}{2} \left(\frac{\mathcal{L}_{\tau} \delta B}{\rho_1^2 \sigma^2} \right) \kappa^2 \eta \rho_1^2 \frac{\sigma^2}{B \delta} dt \\
    & = -  \left( \kappa \frac{\sqrt{B \delta}}{\sigma} \right) \lVert \nabla f(X_t) \rVert_2^2 d t + \text{Noise} + \frac{\kappa^2 \eta \mathcal{L}_{\tau} }{ 2} dt   \\
    & = -  \left( \kappa \frac{\sqrt{B \delta}}{\sigma} \right) \left( \xi \lVert \nabla f(X_t) \rVert_2^2 + (1-\xi) \lVert \nabla f(X_t) \rVert_2^2\right) d t  + \text{Noise} + \frac{\kappa^2 \eta \mathcal{L}_{\tau} }{ 2} dt \\
    & \leq -2 \kappa \mu \frac{\sqrt{B \delta}}{\sigma} \xi \left( f(X_t) + \frac{1-\xi}{\mu \xi} \frac{\lVert \nabla f(X_t) \rVert_2^2}{2} \right)dt  + \text{Noise} + \frac{\kappa^2 \eta \mathcal{L}_{\tau} }{ 2} dt.
\end{align}
Let us now select $\xi$ such that $\frac{1-\xi}{\mu \xi} = \frac{\mathcal{L}_{\tau} \delta B}{\rho_1^2 \sigma^2} $, this means that $\xi = \frac{\sigma^2 \rho_1^2}{\sigma^2 \rho_1^2 + \mu \mathcal{L}_{\tau} \sigma B} \in (0,1)$ and $\frac{1}{\xi} = 1 + \mu \frac{\mathcal{L}_{\tau} \delta B}{\rho_1^2 \sigma^2} $. Since $M_t \rightarrow \nabla f(X_t)$, we have that
\begin{align}
    d H(X_t,V_t) & \leq   -2 \kappa \mu \frac{\sqrt{B \delta}}{\sigma} \xi H(X_t,V_t) dt + \frac{\kappa^2 \eta \mathcal{L}_{\tau}}{ 2} dt  + \text{Noise}.
\end{align}
Therefore,
\begin{align}
    \frac{\E[f(X_t)]}{\xi} = \left(1 + \mu \frac{\mathcal{L}_{\tau} \delta B}{\rho_1^2 \sigma^2}\right)\E[f(X_t)] \leq \E[H(X_t,V_t)] \overset{t \rightarrow \infty}{\leq} \frac{1}{\xi} \frac{\eta \sigma \mathcal{L}_\tau}{4 \mu \sqrt{B}} \frac{\kappa}{\sqrt{\delta}},
\end{align}
which implies that
\begin{equation}
    \E[f(X_t)] \overset{t \rightarrow \infty}{\leq} \frac{\eta \sigma \mathcal{L}_\tau}{4 \mu \sqrt{B}} \frac{\kappa}{\sqrt{\delta}} .
\end{equation}
Analogously,
\begin{equation}
    \E[f(X_t) - f(X_*)] \overset{t \rightarrow \infty}{\leq} \frac{\eta \sigma \mathcal{L}_\tau}{4 \mu \sqrt{B}} \frac{\kappa}{\sqrt{\delta}} .
\end{equation}
which gives the square root scaling law.
\end{proof}

\begin{lemma} 
\label{adp:lemma:HPSR_Adam_Quad}
Under the assumptions of Corollary~\ref{adp:coroll:AdamRescaled}, $f(x) = \frac{x^{\top} H x}{2}$ s.t. $H = \diag(\lambda_1,\cdots,\lambda_d)$ and  $(\nabla f(x) )^2 = \mathcal{O}(\eta)$, the dynamics of Adam implies that $f(X_t) \rightarrow \frac{\eta \sigma d}{4 \sqrt{B}} \frac{\kappa}{\sqrt{\delta}}$.

\end{lemma}
\begin{proof}
Recalling that $(\nabla f(x) )^2 = \mathcal{O}(\eta)$, we have that as $t \rightarrow \infty$, $V_t \rightarrow \frac{\sigma^2}{B \delta} $, and $M_t \rightarrow \lambda X_t$ with high probability. Therefore, in the one-dimensional case
\begin{align}
    d X_t & =-\kappa \frac{\sqrt{B \delta}}{\sigma} \lambda X_t d t \\
    d M_t & = \kappa\sqrt{\eta} \rho_1 \frac{\sigma}{\sqrt{B \delta}} d W_t \\
    d V_t & = 0.
\end{align}
Therefore, if $H(X_t,V_t) := \frac{\lambda X_t^2}{2} + \frac{\lambda \delta B}{\rho_1^2 \sigma^2} \frac{M_t^2}{2},\footnote{Inspired by \citep{barakat2018convergence}}$ we have that by Itô's Lemma,

\begin{align}
    d H(X_t,V_t) & = - (\lambda X_t) \left( \kappa \frac{\sqrt{B \delta}}{\sigma} \lambda X_t \right) d t + \left( \frac{\lambda \delta B}{\rho_1^2 \sigma^2} M_t \right) \kappa\sqrt{\eta} \rho_1 \frac{\sigma}{\sqrt{B \delta}} d W_t \\
    & + \frac{1}{2} \left(\frac{\lambda \delta B}{\rho_1^2 \sigma^2} \right) \kappa^2 \eta \rho_1^2 \frac{\sigma^2}{B \delta} dt \\
    & =   -2 \kappa \lambda \frac{\sqrt{B \delta}}{\sigma} f(X_t)dt + \frac{\kappa^2 \eta \rho_1^2 \sigma^2}{ 2 B \delta} \frac{\lambda \delta B}{\rho_1^2 \sigma^2} dt  + \text{Noise}.
     \\
    & =  -2 \kappa \lambda \frac{\sqrt{B \delta}}{\sigma} f(X_t)dt + \frac{\kappa^2 \eta \lambda }{ 2} dt  + \text{Noise}.
\end{align}
Once again, since $M_t \rightarrow \lambda X_t$, we have that

\begin{equation}
    H(X_t,V_t) = \frac{\lambda X_t^2}{2} + \frac{\lambda \delta B}{\rho_1^2 \sigma^2} \frac{M_t^2}{2} \rightarrow \frac{\lambda X_t^2}{2} + \lambda \frac{\lambda \delta B}{\rho_1^2 \sigma^2} \frac{\lambda X_t^2}{2} = \left( 1 + \lambda \frac{\lambda \delta B}{\rho_1^2 \sigma^2} \right) \frac{\lambda X_t^2}{2}  =: K f(X_t).
\end{equation}
Therefore,
\begin{equation}
    K d \E[f(X_t)] =  -2 \kappa \lambda \frac{\sqrt{B \delta}}{\sigma} \E[f(X_t)]dt + \frac{\kappa^2 \eta \lambda }{ 2}dt,
\end{equation}
which implies that $\E[f(X_t)] \rightarrow \frac{\eta \sigma}{4 \sqrt{B}} \frac{\kappa}{\sqrt{\delta}}$, which also gives the square root scaling law. The generalization to $d$ dimension is analogous and one needs to sum across all the dimensions.
\end{proof}

\begin{lemma} \label{adp:lemma:Adam_StaDistr}
Let $f(x) := \frac{x^{\top} H x}{2}$ where $H = \diag (\lambda_1, \dots, \lambda_d)$. The stationary distribution of Adam is $\left(\E [X_\infty] ], Cov(X_\infty)\right)=\left(0, \frac{\eta}{2} \Sigma^{\frac{1}{2}} H^{-1} \right)$.
\end{lemma}
\begin{proof}
The expected value follows immediately from the fact that
\begin{equation}
    d X_t =-\Sigma^{-\frac{1}{2}}  X_t d t
\end{equation}
For the covariance, we focus on the one-dimensional case. We define $H(X_t,V_t):= \frac{X_t^2}{2} + \frac{\lambda^2}{2\sigma^2 \rho_1^2}\frac{M_t^2}{2}$. With the same arguments as Lemma~\ref{adp:lemma:HPSR_Adam_Quad}, we have
\begin{equation}
    d (X_t)^2 = - \frac{\lambda}{\sigma} X_t^2 dt + \frac{\eta}{2} dt + \text{Noise},
\end{equation}
which implies that
\begin{equation}
    \E[X_t^2] \overset{t \rightarrow 0}{\rightarrow} \frac{\eta}{2} \frac{\sigma}{\lambda}.
\end{equation}
the claim follows by applying the same logic to multiple dimensions.
\end{proof}

In this subsection, we derive the SDE of AdamW defined as defined as
\begin{align}
\label{adp:eq:AdamW_Discr_Update_app}
    & v_{k+1} = \beta_2 v_{k} + (1- \beta_2) \left( \nabla f_{\gamma_{k}}(x_{k}) \right)^2 \\
    & m_{k+1} = \beta_1 m_{k} + (1- \beta_1)  \nabla f_{\gamma_{k}}(x_{k}) \\
    & \hat{m}_{k} = m_{k}\left( 1 - \beta_1^k\right)^{-1} \\
    & \hat{v}_{k} = v_{k}\left( 1 - \beta_2^k\right)^{-1} \\
    & x_{k+1} = x_{k} - \eta \frac{\hat{m}_{k+1}}{\sqrt{\hat{v}_{k+1}}+ \epsilon I_d} - \eta \theta x_k
\end{align}
with $ (x_0, m_0, v_0) \in \mathbb{R}^d\times\mathbb{R}^d\times \mathbb{R}^d$, $\eta \in \R^{>0}$ is the stepsize, $\beta_i = 1 - \rho_i\eta$ for $\rho_1 = \mathcal{O}(\eta^{-\zeta})$ s.t. $\zeta \in (0,1)$, $\rho_2 = \mathcal{O}(1)$, $\theta>0$, the mini-batches $\{ \gamma_k \}$ are modeled as i.i.d.~random variables uniformly distributed on $\{ 1, \cdots, N \}$, and of size $B\geq 1$.

\begin{theorem}\label{adp:thm:AdamW_SDE}
    Under the same assumptions as Theorem~\ref{adp:thm:Adam_SDE}, the SDE of AdamW is
    \begin{align}
    d X_t & =-\frac{\sqrt{\iota_2(t)}}{\iota_1(t)} P_t^{-1} (M_t + \eta \rho_1 \left(\nabla f\left(X_t\right)-M_t\right)) d t - \theta X_t dt \\
    d M_t & =\rho_1\left(\nabla f\left(X_t\right)-M_t\right) d t+\sqrt{\eta} \rho_1 \Sigma^{1 / 2}\left(X_t\right) d W_t \\
    d V_t & =\rho_2\left( (\nabla f(X_t))^2 +  \diag\left(\Sigma\left(X_t\right)\right)-V_t\right) d t.
\end{align}
where $\beta_i = 1 - \eta \rho_i$, $\theta>0$, $\iota_i(t) = 1 - e^{-\rho_i t}$, $t>t_0$, and $P_t = \diag{\sqrt{V_t}} + \epsilon \sqrt{\iota_2(t)}I_d$.
\end{theorem}
\begin{proof}
    The proof is the same as that of Theorem~\ref{adp:thm:Adam_SDE} and the only difference is that $\eta \theta x_k$ is approximated with $\theta X_t dt$.
\end{proof}
Figure~\ref{adp:fig:AdamW_RMSpropW_SDE_Verification} and Figure~\ref{adp:fig:AdamW_RMSpropW_SDE_Verification_App} validate this result on a variety of architectures and datasets.
\begin{remark}
    See Remark~\ref{adp:remark:Need} and Remark~\ref{adp:remark:NoNeed} for a discussion on the regularity of the SDE derived in Theorem~\ref{adp:thm:AdamW_SDE}.
\end{remark}
\begin{corollary} \label{adp:coroll:AdamWRescaled}
    Under the assumptions of Theorem~\ref{adp:thm:AdamW_SDE} with $\Sigma(x)=\sigma^2 I_d$, $\Tilde{\eta} = \kappa \eta$, $\Tilde{B}=B \delta$, $\Tilde{\rho}_1 = \alpha_1 \rho_1$, $\Tilde{\theta}= \xi \theta$, and $\Tilde{\rho}_2 = \alpha_2 \rho_2$
\begin{align}
    d X_t & =-\kappa\frac{\sqrt{\iota_2(t)}}{\iota_1(t)} P_t^{-1} (M_t + \eta \alpha_1 \rho_1  \left(\nabla f\left(X_t\right)-M_t\right)) d t - \kappa \xi \theta X_t dt\\
    d M_t  & =\alpha_1\rho_1\left(\nabla f\left(X_t\right)-M_t\right) d t+\sqrt{\eta} \alpha_1\rho_1 \frac{\sigma}{\sqrt{B \delta}} I_d d W_t \\
    d V_t & =\alpha_2\rho_2\left( (\nabla f(X_t))^2 +  \frac{\sigma^2}{B\delta} I_d-V_t\right) d t.
\end{align}
\end{corollary}

\begin{lemma}[Scaling Law at Convergence] 
\label{adp:lemma:HPSR_AdamW}
Under the assumptions of Corollary~\ref{adp:coroll:AdamWRescaled}, $f$ is $\mu$-strongly convex and $L$-smooth, $\tr(\nabla^2 f(x)) \leq \mathcal{L}_{\tau}$, $X_*=0$, and $(\nabla f(x) )^2 = \mathcal{O}(\eta)$, the asymptotic dynamics of the iterates of AdamW satisfies the novel scaling law if $\kappa = \sqrt{\delta}$ and $\xi = \kappa$ because
\begin{equation}
    \E[f(X_t) - f(X_*)] \overset{t \rightarrow \infty}{\leq} \frac{\eta \mathcal{L}_\tau \sigma L}{2} \frac{\kappa}{2 \mu \sqrt{B \delta} L + \sigma \xi \theta (L + \mu)}
\end{equation}
By enforcing that the speed of $M_t$ and $V_t$ match that of $X_t$, one needs $\Tilde{\rho_i} = \kappa \rho_i$, which implies $\Tilde{\beta}_i = 1 - \kappa(1 - \beta_i)$.
\end{lemma}
\begin{proof}
    The proof is the same as Lemma~\ref{adp:lemma:HPSR_Adam} where we also use $L$-smoothness as in Lemma~\ref{adp:lemma:HPSR_RMSpropW}.
\end{proof}
A similar result can be derived for a general $X_*$: The final expression is very convoluted and brings marginally negligible added value.
\begin{lemma} \label{adp:lemma:AdamW_StaDistr}
For $f(x) := \frac{x^{\top} H x}{2}$, the stationary distribution of AdamW is $\left(\E [X_\infty] ], Cov(X_\infty)\right)=\left(0, \frac{\eta}{2} (H \Sigma^{-\frac{1}{2}}  + \theta I_d)^{-1} \right)$.
\end{lemma}
\begin{proof}
    The proof is the same as Lemma~\ref{adp:lemma:Adam_StaDistr}.
\end{proof}

\section{SDEs from the literature}

\begin{theorem}[Original Malladi's Statement]\label{adp:thm:Malladi_RMSprop_Original}
Let $\sigma_0 := \sigma \eta, \epsilon_0 := \epsilon \eta$, and $c_2 := \frac{1-\beta}{\eta^2}$. Define the state of the SDE as $L_t=\left(X_t, u_t\right)$ and the dynamics as
\begin{align}
    & d X_t=-P_t^{-1}\left(\nabla f\left(X_t\right) d t+\sigma_0 \Sigma^{1 / 2}\left(X_t\right) d W_t\right) \\  &du_t=c_2\left(\diag\left(\Sigma\left(X_t\right)\right)-u_t\right) d t
\end{align}
where $P_t:=\sigma_0 \diag\left(u_t\right)^{1 / 2}+\epsilon_0 I_d$.
\end{theorem}

\begin{theorem}[Informal Statement of Theorem C.2 \citet{Malladi2022AdamSDE}]
\label{adp:thm:Malladi_RMSprop}
    Under sufficient regularity conditions and $ \nabla f(x) = \mathcal{O}(\sqrt{\eta})$, the following SDE is an order $1$ weak approximation of RMSprop:
\begin{align}
\label{adp:eq:RMSprop_Malladi_SDE}
    & d X_t = - P_t^{-1} (\nabla f(X_t) dt + \sqrt{\eta} \Sigma(X_t)^{\frac{1}{2}} d W_t) \\
    & d V_t = \rho( \diag(\Sigma(X_t)) - V_t)) dt,
\end{align}
where $\beta = 1-\eta \rho$, $\rho = \mathcal{O}(1)$, and $P_t:=  \diag\left(V_t\right)^{\frac{1}{2}}+\epsilon I_d$.
\end{theorem}

\begin{lemma}
    Theorem~\ref{adp:thm:Malladi_RMSprop_Original} and Theorem~\ref{adp:thm:Malladi_RMSprop} are equivalent.
\end{lemma}
\begin{proof}
    It follows by applying time rescaling $t := \eta \xi$ and observing that $W_t = W_{\eta \xi} = \sqrt{\eta} W_{\xi}$.
\end{proof}

\begin{theorem}[Original Malladi's Statement]\label{adp:thm:Malladi_Adam_Original}
Let $c_1 :=\left(1-\beta_1\right) / \eta^2, c_2 :=\left(1-\beta_2\right) / \eta^2$ and define $\sigma_0, \epsilon_0$ in Theorem~\ref{adp:thm:Malladi_RMSprop_Original}. Let $\iota_1(t) := 1-\exp \left(-c_1 t\right)$ and $\iota_2(t) := 1-\exp \left(-c_2 t\right)$. Define the state of the SDE as $L_t=\left(X_t, m_t, u_t\right)$ and the dynamics as
\begin{align}
    & d X_t=-\frac{\sqrt{\iota_2(t)}}{\iota_1(t)} P_t^{-1} m_t d t \\
    & d m_t =c_1\left(\nabla f\left(X_t\right)-m_t\right) d t+\sigma_0 c_1 \Sigma^{1 / 2}\left(X_t\right) d W_t, \\
& d u_t =c_2\left(\diag\left(\Sigma\left(X_t\right)\right)-u_t\right) d t,
\end{align}
where $P_t:=\sigma_0 \diag\left(u_t\right)^{1 / 2}+\epsilon_0 \sqrt{\iota_2(t)} I_d$.
\end{theorem}

\begin{theorem}[Informal Statement of Theorem D.2 \citet{Malladi2022AdamSDE}] \label{adp:thm:MalladiAdam}
Under sufficient regularity conditions and $ \nabla f(x) = \mathcal{O}(\sqrt{\eta})$, the following SDE is an order $1$ weak approximation of Adam:
\begin{align}
\label{adp:eq:Adam_Malladi_SDE}
    d X_t & =-\frac{\sqrt{\iota_2(t)}}{\iota_1(t)} P_t^{-1} M_t d t \\
    d M_t & =\rho_1\left(\nabla f\left(X_t\right)-M_t\right) d t+\sqrt{\eta} \rho_1 \Sigma^{1 / 2}\left(X_t\right) d W_t \\
    d V_t & =\rho_2\left( \diag\left(\Sigma\left(X_t\right)\right)-V_t\right) d t.
\end{align}
where $\beta_i = 1 - \eta \rho_i$, $\iota_i(t) = 1 - e^{-\rho_i t}$, $\rho_i = \mathcal{O}(1)$, and $P_t = \diag{\sqrt{V_t}} + \epsilon \sqrt{\iota_2(t)}I_d$.
\end{theorem}
\begin{lemma}
    Theorem~\ref{adp:thm:Malladi_Adam_Original} and Theorem~\ref{adp:thm:MalladiAdam} are equivalent.
\end{lemma}
\begin{proof}
    It follows by applying time rescaling $t := \eta \xi$ and observing that $W_t = W_{\eta \xi} = \sqrt{\eta} W_{\xi}$.
\end{proof}

\section{SDEs can neither be derived nor used naively}\label{adp:sec:BackgroundApp}
\vspace{-2mm}
In this section, we provide a gentle introduction to the meaning of deriving an SDE model for an optimizer and discuss how SDEs have been used to derive scaling laws. To aid the intuition of the reader, we informally derive an SDE for SGD with learning rate $\eta$, mini-batches $\gamma_B$ of size $B$, and starting point $x_0 = x$, which we dub $\text{SGD}^{(\eta, B)}$. The iterates are given by:
\begin{align} \label{adp:eq:SGD_Discr_Update}
x_{k+1} = x_k - \eta \nabla f_{\gamma_k^{B}}(x_k)
\end{align}
which for $U_k := \sqrt{\eta} (\nabla f(x_k) - \nabla f_{\gamma_k^{B}}(x_k)), $ we rewrite as
\begin{align}
     x_k - \eta \nabla f(x_k) + \sqrt{\eta} U_k,
\end{align}
where $\E[U_k] = 0$ and $Cov(U_k) = \frac{\eta}{B} \Sigma(x_k) = \frac{\eta}{B} \frac{1}{n}\sum_{i =0}^{n} (\nabla f(x_k) - \nabla f_{i}(x_k))(\nabla f(x) - \nabla f_{i}(x_k))^{\top}$. If we now consider the SDE
\begin{equation} \label{adp:eq:SGD_SDE}
    dX_t = -\nabla f(X_t) dt + \sqrt{\frac{\eta}{B}} \Sigma(X_t)^{\frac{1}{2}}d W_t,
\end{equation}
its Euler-Maruyama discretization with step $\Delta t = \eta$ and $Z_k \sim \mathcal{N}(0,I_d)$ is
\begin{equation} \label{adp:eq:SDE_SGD_Discr}
    X_{k+1} = X_k - \eta \nabla f(X_k) + \sqrt{\eta} \sqrt{\frac{\eta}{B}} \Sigma(X_t)^{\frac{1}{2}} Z_k.
\end{equation}
Since Eq.~\ref{adp:eq:SGD_Discr_Update} and Eq.~\ref{adp:eq:SDE_SGD_Discr} share the first two moments, it is reasonable that by identifying $t = k \eta$, the SDE in Eq.~\ref{adp:eq:SGD_SDE} is a good model to describe the iterates of SGD in Eq.~\ref{adp:eq:SGD_Discr_Update}.

Informally, we need a ``good model'', which is an SDE that is close to the real optimizer. This is formalized in the following definition which comes from the field of numerical analysis of SDEs \citep[see][]{mil1986weak} and bounds the disparity between the discrete and the continuous process.

\begin{definition}[Weak Approximation]\label{adp:def:weak_approximationApp}
A continuous-time stochastic process $\{X_t\}_{ t \in [0, T]}$ is an order $\alpha$ weak approximation (or $\alpha$-order SDE) of a discrete stochastic process $\{x_k\}_{k=0}^{\lf T/\eta \rf}$ if for every polynomial growth function $g$, there exists a positive constant $C$, independent of the stepsize $\eta$, such that $ \max _{k=0, \ldots, \lf T/\eta \rf}\left|\E g\left(x_k\right)-\E g\left(X_{k \eta}\right)\right| \leq C \eta^\alpha.$
\end{definition}

To see if an SDE satisfies such a definition, one has to check that for $\bar{\Delta}=x_1-x$ and $ \Delta=X_\eta-x$,
\begin{enumerate}
    \item $\left|\E \Delta_{i}-\E \bar{\Delta}_{i}\right| = \mathcal{O}(\eta^{2}), \quad \forall i = 1, \ldots, d$;
    \item $\left|\E \Delta_{i} \Delta_{j} - \E \bar{\Delta}_{i} \bar{\Delta}_{j}\right| =\mathcal{O}(\eta^{2}), \quad \forall i,j = 1, \ldots, d$.
\end{enumerate}

\textbf{Example:} Let us prove that the SDE in Eq.~\ref{adp:eq:SGD_SDE} is a valid approximation of $\text{SGD}^{(\eta, B)}$: The first condition is easily verified. Coming to the second condition, we have that
\begin{enumerate}
    \item $\E \Delta_{i} \Delta_{j} = \eta^2 \partial_i f(x)\partial_j f(x) + \frac{\eta^2}{B} \Sigma(x)$;
    \item $\E \bar{\Delta}_{i} \bar{\Delta}_{j} = \eta^2 \partial_i f(x)\partial_j f(x) +\frac{\eta^2}{B}  \Sigma(x) + \mathcal{O}(\eta^3)$;
\end{enumerate}
whose difference is of order $\eta^3$ and thus satisfies the condition. However, we observe that if the scale of the noise is too small w.r.t. $\eta$, i.e., $\Sigma(x) = \mathcal{O}(\eta^{\alpha})$ for $\alpha\geq 0$, then the \textbf{simplest} SDE model describing $\text{SGD}^{(\eta, B)}$ is the ODE $dX_t = - \nabla f(X_t) dt$ as in that case
\begin{enumerate}
    \item $\E \Delta_{i} \Delta_{j} = \eta^2 \partial_i f(x)\partial_j f(x) + \mathcal{O}(\eta^{2 + \alpha}) $;
    \item $\E \bar{\Delta}_{i} \bar{\Delta}_{j} = \eta^2 \partial_i f(x)\partial_j f(x) + \mathcal{O}(\eta^2)$,
\end{enumerate}
whose difference is also of order $\eta^2$. Much differently, if $\Sigma(x) = \mathcal{O}(\eta^{-\alpha})$ for $\alpha >0$, the simplest model is the SDE in Eq.~\ref{adp:eq:SGD_SDE}. We highlight that $\textit{simplest}$ does not mean $\textit{best}$: The SDE is more accurate than the ODE even in a regime with low noise, but this observation serves as a provocation. One has to pay attention when deriving SDEs: Some models are more realistic than others.

Let us dig deeper into this thought as we derive \textbf{two} SDEs for SGD with learning rate $\Tilde{\eta}:= \kappa \eta$ and batch size $\Tilde{B}:= \delta B$ for $\kappa > 1$ and $\delta > 1$, which we dub $\text{SGD}^{(\Tilde{\eta}, \Tilde{B})}$. The first is derived considering that the learning rate is $\Tilde{\eta}$ and carries an error of order $\mathcal{O}(\Tilde{\eta})$ w.r.t. $\text{SGD}^{(\Tilde{\eta}, \Tilde{B})}$
\begin{equation} \label{adp:eq:SGD_SDE_Rescaled_W}
    dX_t = -\nabla f(X_t) dt + \sqrt{\frac{\Tilde{\eta}}{\Tilde{B}}} \Sigma(X_t)^{\frac{1}{2}}d W_t = -\nabla f(X_t) dt + \sqrt{\frac{\eta \kappa}{B \delta}} \Sigma(X_t)^{\frac{1}{2}}d W_t.
\end{equation}
The second one instead is derived considering $\eta$ as the learning rate and $\kappa$ as a constant ``scheduler''. Consistently with \citep{li2017stochastic}, the SDE which  carries an error of order $\mathcal{O}(\eta)$ w.r.t. $\text{SGD}^{(\Tilde{\eta}, \Tilde{B})}$ is
\begin{equation}
    \label{adp:eq:SGD_SDE_Rescaled_T}
    d X_t = - \kappa \nabla f(X_t) dt +\kappa \sqrt{\frac{\eta}{B\delta}} \Sigma(X_t)^{\frac{1}{2}} d W_t.
\end{equation}
While they both are valid models, there are three reasons why one should prefer the latter:
\begin{enumerate}
    \item It fully reflects the fact that a larger learning rate results in a faster and noisier dynamics;
    \item It has intrinsically less error than the other;
    \item It is consistent with the optimizer in that there is no combination of $\kappa$ and $\delta$ that can ever leave the dynamics unchanged.
\end{enumerate}
\subsection{Deriving scaling laws} \label{adp:subsec:ScalingRules}
\citet{jastrzkebski2017three} observed that only the ratio between $\eta$ and $B$ matters in determining the dynamics of Eq.~\ref{adp:eq:SDE_SGD_Discr}. Therefore, they argue that for $\kappa = \delta$ the SDE for $\text{SGD}^{(\kappa \eta, \delta B)}$ coincides with that of $\text{SGD}^{(\eta, B)}$ and that this implies that the path properties of the optimizers are the same. On the contrary, the path of $\text{SGD}^{(\eta, B)}$ strongly depends on the hyperparameters: The speed and volatility of the dynamics are driven by $\eta$, and no choice of $B$ can undo this. We remind the reader that the goal of these rules is not to keep the dynamics of the optimizers unaltered, but rather to give a practical way to change a hyperparameter, e.g., $\eta$, and have a principled way to adjust the others, e.g., $B$, such that the performance of the optimizer is preserved. Therefore, we propose deriving scaling laws as we preserve certain relevant quantities of the dynamics such as the convergence bound on the expected loss. To show this quantitatively, we use this rationale to derive the scaling law of SGD as we aim at preserving the asymptotic loss level.

\begin{lemma}\label{adp:lemma:counterexample1}
If $f$ is a $\mu$ strongly convex function, $\tr(\nabla^2 f(x)) \leq \mathcal{L}_{\tau}$ and $\Sigma(x) = \sigma^2 I_d$, then:
\begin{enumerate}
    \item Under the dynamics of Eq.~\ref{adp:eq:SGD_SDE} we have:
    \begin{equation}
            \E[f(X_t) - f(X_*)] \leq (f(X_0) - f(X_*)) e^{- 2 \mu t} + \frac{\eta}{2} \frac{\mathcal{L}_{\tau} \sigma^2}{2 \mu B} \left(1 - e^{- 2 \mu t}\right);
    \end{equation}
    \item Under the dynamics of Eq.~\ref{adp:eq:SGD_SDE_Rescaled_W} we have:
    \begin{equation}
            \E[f(X_t) - f(X_*)] \leq (f(X_0) - f(X_*)) e^{- 2 \mu t} + \frac{\eta}{2} \frac{\mathcal{L}_{\tau} \sigma^2}{2 \mu B}  \frac{\kappa}{\delta}\left(1 - e^{- 2 \mu t}\right);
    \end{equation}
    \item Under the dynamics of Eq.~\ref{adp:eq:SGD_SDE_Rescaled_T} we have:
    \begin{equation}
            \E[f(X_t) - f(X_*)] \leq (f(X_0) - f(X_*)) e^{- 2 \mu \kappa t} + \frac{\eta}{2} \frac{\mathcal{L}_{\tau} \sigma^2}{2 \mu B}  \frac{\kappa}{\delta}\left(1 - e^{- 2 \mu \kappa t}\right).
    \end{equation}
\end{enumerate}
\end{lemma}
The first bound implies that the asymptotic limit of the expected loss for $\text{SGD}^{(\eta,B)}$ is $\frac{\eta}{2} \frac{\mathcal{L}_{\tau} \sigma^2}{2 \mu B}$. The last two bounds predict that the asymptotic loss level for $\text{SGD}^{(\Tilde{\eta}, \Tilde{B})}$ is $\frac{\eta}{2} \frac{\mathcal{L}_{\tau} \sigma^2}{2 \mu B}  \frac{\kappa}{\delta}$. Since the objective of the scaling law is to find $\kappa$ and $\delta$ such that $\text{SGD}^{(\Tilde{\eta}, \Tilde{B})}$ achieves the same loss level as $\text{SGD}^{(\eta,B)}$, we recover the linear scaling law setting $\kappa=\delta$. However, only the last bound can correctly capture the fact that the dynamics of $\text{SGD}^{(\Tilde{\eta}, \Tilde{B})}$ is $\kappa$ times faster than that of $\text{SGD}^{(\eta,B)}$.

We thus conclude that:

\begin{enumerate}
    \item Eq.~\ref{adp:eq:SGD_SDE_Rescaled_T} is a better model for $\text{SGD}^{(\Tilde{\eta}, \Tilde{B})}$ as it represents the dynamics more accurately;
    \item Maintaining the shape of the SDE does not preserve the path properties of the optimizer;
    \item Deriving a scaling law uniquely from the SDE might lead to the wrong conclusions in the general case.
\end{enumerate}

\vspace{0.2cm}

\begin{remark}\label{adp:remark:MalladiScalingRule} In \citet[Theorem~5.3]{Malladi2022AdamSDE} proposes a formal derivation of a scaling law for RMSprop. Following the perspective of \citet{jastrzkebski2017three}, the authors suggest that a scaling law that leaves their SDE unchanged would also preserve the dynamics of the RMSprop iterates. We note, however, that an SDE is defined not only by the equation that governs the dynamics but also by its initial condition \citep[Section~5]{karatzas2014brownian}. Although the scaling law in question leaves the differential equation unchanged, it modifies the initial condition of the process $u_t$, and hence, the overall SDE is altered. This observation suggests that the claim and proof in \citet{Malladi2022AdamSDE} may need to be revisited.

Furthermore, the rule appears to be valid only in the vicinity of convergence, as the corresponding SDE is applicable primarily in that regime. Additionally, Lemma~\ref{adp:lemma:counterexample1} provides concrete evidence that maintaining the form of the SDE does not necessarily imply that the path properties of the optimizer are preserved. We offer these clarifications with the hope of contributing constructively to the discussion. \end{remark}

\section{Experiments} \label{adp:sec:Exper}
In this section, we provide the modeling choices and instructions to replicate our experiments. The code is implemented in Python 3 \citep{10.5555/1593511} mainly using NumPy \citep{harris2020array}, scikit-learn \citep{scikit-learn}, and JAX \citep{jax2018github}.

\subsection{SignSGD: SDE validation (Figure~\ref{adp:fig:SignSGD_SDE_Validation})}
In this subsection, we describe the experiments we run to produce Figure~\ref{adp:fig:SignSGD_SDE_Validation}: The loss dynamics of SignSGD and that of our SDE match on average.

\paragraph{DNN on Breast Cancer Dataset \citep{Dua:2019}.} This paragraph refers to the \textit{top-left} of Figure~\ref{adp:fig:SignSGD_SDE_Validation}. The DNN has $10$ dense layers with $20$ neurons each activated with a ReLU. We minimize the binary cross-entropy loss. We run SignSGD for $50000$ epochs as we calculate the full gradient and inject it with Gaussian noise $Z \sim \mathcal{N}(0, \sigma^2 I_d)$ where $\sigma=1$. The learning rate is $\eta =0.001$. Similarly, we integrate the SignSGD SDE (Eq.~\ref{adp:eq:SignSGD_SDE_Simplified_WildNoise_Insights}) with Euler-Maruyama  (Algorithm~\ref{app:algo:euler_maruyama}) with $\Delta t = \eta$. Results are averaged over $3$ runs and the shaded areas are the average $\pm$ the standard deviation.

\paragraph{CNN on MNIST \citep{deng2012mnist}.} This paragraph refers to the \textit{top-right} of Figure~\ref{adp:fig:SignSGD_SDE_Validation}. The CNN has a $(3,3,32)$ convolutional layer with stride $1$, followed by a ReLU activation, a $(2,2)$ max pool layer with stride $(2,2)$, a $(3,3,32)$ convolutional layer with stride $1$, a ReLU activation, a $(2,2)$ max pool layer with stride $(2,2)$. Then the activations are flattened and passed through a dense layer that compresses them into $128$ dimensions, a final ReLU activation, and a final dense layer into the output dimension $10$. The output finally goes through a softmax as we minimize the cross-entropy loss. We run SignSGD for $60000$ epochs as we calculate the full gradient and inject it with Gaussian noise $Z \sim \mathcal{N}(0, \sigma^2 I_d)$ where $\sigma=0.4$. The learning rate is $\eta =0.001$. Similarly, we integrate the SignSGD SDE (Eq.~\ref{adp:eq:SignSGD_SDE_Simplified_WildNoise_Insights}) with Euler-Maruyama  (Algorithm~\ref{app:algo:euler_maruyama}) with $\Delta t = \eta$. Results are averaged over $3$ runs, and the shaded areas are the average $\pm$ the standard deviation.

\paragraph{Transformer on MNIST.} This paragraph refers to the \textit{bottom-left} of Figure~\ref{adp:fig:SignSGD_SDE_Validation}. The architecture is a scaled-down version of \citep{dosovitskiy2020image}, where the hyperparameters are \textit{patch size}=$28$, \textit{out features}=$10$, \textit{width}=$48$, \textit{depth}=$3$, \textit{num heads}=$6$, and \textit{dim ffn}=$192$. We minimize the cross-entropy loss as we run SignSGD for $5000$ epochs as we calculate the full gradient and inject it with Gaussian noise $Z \sim \mathcal{N}(0, \sigma^2 I_d)$ where $\sigma=1$. The learning rate is $\eta =0.001$. Similarly, we integrate the SignSGD SDE (Eq.~\ref{adp:eq:SignSGD_SDE_Simplified_WildNoise_Insights}) with Euler-Maruyama (Algorithm~\ref{app:algo:euler_maruyama}) with $\Delta t = \eta$. Results are averaged over $3$ runs and the shaded areas are the average $\pm$ the standard deviation.

\paragraph{ResNet on CIFAR-10 \citep{krizhevsky2009learning}.} This paragraph refers to the \textit{bottom-right} of Figure~\ref{adp:fig:SignSGD_SDE_Validation}. The ResNet has a $(3,3,32)$ convolutional layer with stride $1$, followed by a ReLU activation, a second $(3,3,32)$ convolutional layer with stride $1$, followed by a residual connection from the first convolutional layer, then a $(2,2)$ max pool layer with stride $(2,2)$. Then the activations are flattened and passed through a dense layer that compresses them into $128$ dimensions, a final ReLU activation, and a final dense layer into the output dimension $10$. The output finally goes through a softmax as we minimize the cross-entropy loss. We run SignSGD for $5000$ epochs as we calculate the full gradient and inject it with Gaussian noise $Z \sim \mathcal{N}(0, \sigma^2 I_d)$ where $\sigma=1$. The learning rate is $\eta =0.001$. Similarly, we integrate the SignSGD SDE (Eq.~\ref{adp:eq:SignSGD_SDE_Simplified_WildNoise_Insights}) with Euler-Maruyama  (Algorithm~\ref{app:algo:euler_maruyama}) with $\Delta t = \eta$. Results are averaged over $3$ runs and the shaded areas are the average $\pm$ the standard deviation.

\subsection{SignSGD: insights validation (Figure~\ref{adp:fig:SignSGD_Results_Validation})}

In this subsection, we describe the experiments we run to produce Figure~\ref{adp:fig:SignSGD_Results_Validation}: We successfully validate them all.

\paragraph{Phases: Lemma~\ref{adp:lemma:three_phases_Insights} and Lemma~\ref{adp:lemma:SignSGD_dynam_loss_Insights}.} In this paragraph, we describe how we validated the existence of the phases of SignSGD as predicted in Lemma~\ref{adp:lemma:three_phases_Insights} and Lemma~\ref{adp:lemma:SignSGD_dynam_loss_Insights}. To produce the \textit{top-left} of Figure~\ref{adp:fig:SignSGD_Results_Validation}, we simulated the \textit{full SDE} (Eq.~\ref{adp:eq:SignSGD_SDE}) and the one describing Phase 3 (Eq.~\ref{adp:sde:signsgd_ph3_Insights}). The optimized function is $f(x) = \frac{x^{\top}H x}{2}$ for $H = \diag(1,2)$, $x_0$ drawn (and fixed for all runs) from a normal distribution $\mathcal{N}(0,0.01)$, $\eta =0.001$, and $\Sigma = \sigma^2 I_d$ where $\sigma = 0.1$. We integrate the SDEs with Euler-Maruyama  (Algorithm~\ref{app:algo:euler_maruyama}) with $\Delta t = \eta$ and for $3000$ iterations. Results are averaged over $500$ runs and the shaded areas are the average $\pm$ the standard deviation. Clearly, the two SDEs share the same dynamics.

To produce the \textit{top-right} of Figure~\ref{adp:fig:SignSGD_Results_Validation}, we repeat the above as $x_0$ drawn (and fixed for all runs) from a normal distribution $\mathcal{N}(0,1)$. Then, we plot the average loss values together with the theoretical prediction of Phase 1 and Phase 3: They perfectly overlap.

\paragraph{Stationary distribution: Lemma~\ref{adp:lemma:SignSGD_StaDistr_insights}.} In this paragraph, we describe how we validated the convergence behavior predicted in Lemma~\ref{adp:lemma:SignSGD_StaDistr_insights}. To produce the \textit{bottom-left} of Figure~\ref{adp:fig:SignSGD_Results_Validation}, we run SignSGD on $f(x) = \frac{x^{\top}H x}{2}$ for $H = \diag(1,2)$, $x_0 = (0.001,0.001)$, $\eta =0.001$ and $\Sigma = \sigma^2 I_d$ where $\sigma = 0.1$. We run this for $5000$ times and report the evolution of the moments. Then, we add lines representing the theoretical predictions derived in Lemma~\ref{adp:lemma:SignSGD_StaDistr_insights}: They match.

\paragraph{Schedulers: Lemma~\ref{adp:lemma:Schedulers_Insights}.} In this paragraph, we describe how we validated the convergence behavior predicted in Lemma~\ref{adp:lemma:Schedulers_Insights}. To produce the \textit{bottom-right} of Figure~\ref{adp:fig:SignSGD_Results_Validation}, we run SignSGD on $f(x) = \frac{x^{\top}H x}{2}$ for $H = \diag(1,2)$, $x_0 = (0.01,0.01)$, $\eta =0.01$ and $\Sigma = \sigma^2 I_d$ where $\sigma = 0.1$. We used the scheduler $\eta^{\vartheta}_t = \frac{1}{(t+1)^\vartheta}$ for $\vartheta \in \{0.1, 0.5, 1.5 \}$. For the first two choices of $\vartheta$, $\eta^{\vartheta}_t$ satisfies our sufficient condition for the convergence of SignSGD: In the figure, we observe that indeed SignSGD converges to 0 with the same speed as the one predicted in the Lemma. For $\vartheta=1.5$,  we observe that SignSGD does not converge following the theoretical curve because it does not satisfy our sufficient condition. Results are averaged over $500$ runs.

\subsection{RMSprop: SDE validation (Figure~\ref{adp:fig:RMSprop_SDE_Verification_Quadratic_EmbSaddle} and Figure~\ref{adp:fig:RMSprop_SDE_Verification})}
In this subsection, we describe the experiments we run to produce Figure~\ref{adp:fig:RMSprop_SDE_Verification_Quadratic_EmbSaddle} and Figure~\ref{adp:fig:RMSprop_SDE_Verification}: The dynamics of our SDE matches that of RMSprop better than the SDE derived in \citep{Malladi2022AdamSDE}.

\paragraph{Quadratic convex function.} This paragraph refers to the \textit{top-left} and \textit{top-right} of Figure~\ref{adp:fig:RMSprop_SDE_Verification_Quadratic_EmbSaddle}. We optimize the function $f(x) = \frac{x^{\top} H x}{2}$ where $H = \diag(10,2)$. We run RMSprop for $2000$ epochs as we calculate the full gradient and inject it with Gaussian noise $Z \sim \mathcal{N}(0, \sigma^2 I_d)$ where $\sigma = 0.1$. The learning rate is $\eta =0.01$, $\beta = 0.99$. Similarly, we integrate our RMSprop SDE (Eq.~\ref{adp:eq:RMSprop_SDE}) and that of Malladi (Eq.~\ref{adp:eq:RMSprop_Malladi_SDE}) with Euler-Maruyama (Algorithm~\ref{app:algo:euler_maruyama}) with $\Delta t = \eta$. Results are averaged over $500$ runs and the shaded areas are the average $\pm$ the standard deviation: Our SDE matches RMSprop much better.

\paragraph{Embedded saddle.} This paragraph refers to the \textit{bottom-left} and \textit{bottom-right} of Figure~\ref{adp:fig:RMSprop_SDE_Verification_Quadratic_EmbSaddle}. We optimize the function $f(x) = \frac{x^{\top} H x}{2} + \frac{1}{4}\lambda \sum_{i=1}^2 x_i^4 -  \frac{\xi}{3}\sum_{i=1}^2 x_i^3$ where $H = \diag(-1,2)$, $\lambda=1$, and $\xi = 0.1$. We run RMSprop for $1600$ epochs as we calculate the full gradient and inject it with Gaussian noise $Z \sim \mathcal{N}(0, \sigma^2 I_d)$ where $\sigma = 0.01$. The learning rate is $\eta =0.01$, $\beta = 0.99$. Similarly, we integrate our RMSprop SDE (Eq.~\ref{adp:eq:RMSprop_SDE}) and that of Malladi (Eq.~\ref{adp:eq:RMSprop_Malladi_SDE}) with Euler-Maruyama (Algorithm~\ref{app:algo:euler_maruyama}) with $\Delta t = \eta$. Results are averaged over $500$ runs and the shaded areas are the average $\pm$ the standard deviation: Our SDE matches RMSprop much better.

\paragraph{DNN on Breast Cancer Dataset.} This paragraph refers to the \textit{top-left} of Figure~\ref{adp:fig:RMSprop_SDE_Verification}. The architecture and loss are the same as used above for SignSGD. We run RMSprop for $2000$ epochs as we calculate the full gradient and inject it with Gaussian noise $Z \sim \mathcal{N}(0, \sigma^2 I_d)$ where $\sigma = 10^{-2}$. The learning rate is $\eta =10^{-4}$, $\beta = 0.9995$. Similarly, we integrate our RMSprop SDE (Eq.~\ref{adp:eq:RMSprop_SDE}) and that of Malladi (Eq.~\ref{adp:eq:RMSprop_Malladi_SDE}) with Euler-Maruyama (Algorithm~\ref{app:algo:euler_maruyama}) with $\Delta t = \eta$. Results are averaged over $3$ runs and the shaded areas are the average $\pm$ the standard deviation: Our SDE matches RMSprop much better.

\paragraph{CNN on MNIST.} This paragraph refers to the \textit{top-right} of Figure~\ref{adp:fig:RMSprop_SDE_Verification}. The architecture and loss are the same as used above for SignSGD. We run RMSprop for $100000$ epochs as we calculate the full gradient and inject it with Gaussian noise $Z \sim \mathcal{N}(0, \sigma^2 I_d)$ where $\sigma=10^{-2}$. The learning rate is $\eta =10^{-4}$, $\beta = 0.999$. Similarly, we integrate our RMSprop SDE (Eq.~\ref{adp:eq:RMSprop_SDE}) and that of Malladi (Eq.~\ref{adp:eq:RMSprop_Malladi_SDE}) with Euler-Maruyama (Algorithm~\ref{app:algo:euler_maruyama}) with $\Delta t = \eta$. Results are averaged over $3$ runs, and the shaded areas are the average $\pm$ the standard deviation: Our SDE matches RMSprop much better.

\paragraph{Transformer on MNIST.} This paragraph refers to the \textit{bottom-left} of Figure~\ref{adp:fig:RMSprop_SDE_Verification}. The architecture and loss are the same as used above for SignSGD. We run RMSprop for $2000$ epochs as we calculate the full gradient and inject it with Gaussian noise $Z \sim \mathcal{N}(0, \sigma^2 I_d)$ where $\sigma=10^{-2}$. The learning rate is $\eta =10^{-3}$, $\beta = 0.995$. Similarly, we integrate our RMSprop SDE (Eq.~\ref{adp:eq:RMSprop_SDE}) and that of Malladi (Eq.~\ref{adp:eq:RMSprop_Malladi_SDE}) with Euler-Maruyama (Algorithm~\ref{app:algo:euler_maruyama}) with $\Delta t = \eta$. Results are averaged over $3$ runs and the shaded areas are the average $\pm$ the standard deviation: Our SDE matches RMSprop much better.

\paragraph{ResNet on CIFAR-10.} This paragraph refers to the \textit{bottom-right} of Figure~\ref{adp:fig:RMSprop_SDE_Verification}. The architecture and loss are the same as used above for SignSGD. We run RMSprop for $500$ epochs as we calculate the full gradient and inject it with Gaussian noise $Z \sim \mathcal{N}(0, \sigma^2 I_d)$ where $\sigma=10^{-4}$. The learning rate is $\eta =10^{-4}$, $\beta = 0.9999$. Similarly, we integrate our RMSprop SDE (Eq.~\ref{adp:eq:RMSprop_SDE}) and that of Malladi (Eq.~\ref{adp:eq:RMSprop_Malladi_SDE}) with Euler-Maruyama (Algorithm~\ref{app:algo:euler_maruyama}) with $\Delta t = \eta$. Results are averaged over $3$ runs and the shaded areas are the average $\pm$ the standard deviation: Our SDE matches RMSprop much better.

\subsection{Adam: SDE validation (Figure~\ref{adp:fig:Adam_SDE_Verification_Quadratic_EmbSaddle} and Figure~\ref{adp:fig:Adam_SDE_Verification})}
In this subsection, we describe the experiments we run to produce Figure~\ref{adp:fig:Adam_SDE_Verification} and Figure~\ref{adp:fig:Adam_SDE_Verification_Quadratic_EmbSaddle}: The dynamics of our SDE matches that of Adam better than that derived in \citep{Malladi2022AdamSDE}.

\paragraph{Quadratic convex function.} This paragraph refers to the \textit{top-left} and \textit{top-right} of Figure~\ref{adp:fig:Adam_SDE_Verification_Quadratic_EmbSaddle}. We optimize the function $f(x) = \frac{x^{\top} H x}{2}$ where $H = \diag(10,2)$. We run Adam for $50000$ epochs as we calculate the full gradient and inject it with Gaussian noise $Z \sim \mathcal{N}(0, \sigma^2 I_d)$ where $\sigma = 0.01$. The learning rate is $\eta =0.001$, $\beta_1 = 0.9$, and $\beta_2=0.999$. Similarly, we integrate our Adam SDE (Eq.~\ref{adp:eq:Adam_SDE}) and that of Malladi (Eq.~\ref{adp:eq:Adam_Malladi_SDE}) with Euler-Maruyama (Algorithm~\ref{app:algo:euler_maruyama}) with $\Delta t = \eta$. Results are averaged over $500$ runs and the shaded areas are the average $\pm$ the standard deviation: Our SDE matches Adam much better.

\paragraph{Embedded saddle.} This paragraph refers to the \textit{bottom-left} and \textit{bottom-right} of Figure~\ref{adp:fig:Adam_SDE_Verification_Quadratic_EmbSaddle}.  We optimize the function $f(x) = \frac{x^{\top} H x}{2} + \frac{1}{4}\lambda \sum_{i=1}^2 x_i^4 - \frac{\xi}{3}\sum_{i=1}^2 x_i^3$ where $H = \diag(-1,2)$, $\lambda=1$, and $\xi = 0.1$. We run Adam as we calculate the full gradient and inject it with Gaussian noise $Z \sim \mathcal{N}(0, \sigma^2 I_d)$ where $\sigma=0.1$. The learning rate is $\eta =0.001$, $\beta_1 = 0.9$, and $\beta_2=0.999$. Similarly, we integrate our Adam SDE (Eq.~\ref{adp:eq:Adam_SDE}) and that of Malladi (Eq.~\ref{adp:eq:Adam_Malladi_SDE}) with Euler-Maruyama (Algorithm~\ref{app:algo:euler_maruyama}) with $\Delta t = \eta$. Results are averaged over $500$ runs and the shaded areas are the average $\pm$ the standard deviation: Our SDE matches Adam much better.

\paragraph{DNN on Breast Cancer Dataset.} This paragraph refers to the \textit{top-left} of Figure~\ref{adp:fig:Adam_SDE_Verification}. The architecture and loss are the same as used above for SignSGD. We run Adam for $2000$ epochs as we calculate the full gradient and inject it with Gaussian noise $Z \sim \mathcal{N}(0, \sigma^2 I_d)$ where $\sigma=10^{-2}$. The learning rate is $\eta =10^{-4}$, $\beta_1 = 0.99$, and $\beta_2=0.999$. Similarly, we integrate our Adam SDE (Eq.~\ref{adp:eq:Adam_SDE}) and that of Malladi (Eq.~\ref{adp:eq:Adam_Malladi_SDE}) with Euler-Maruyama (Algorithm~\ref{app:algo:euler_maruyama}) with $\Delta t = \eta$. Results are averaged over $3$ runs and the shaded areas are the average $\pm$ the standard deviation: Our SDE matches Adam much better.

\paragraph{CNN on MNIST.} This paragraph refers to the \textit{top-right} of Figure~\ref{adp:fig:Adam_SDE_Verification}. The architecture and loss are the same as used above for SignSGD. We run Adam for $40000$ epochs as we calculate the full gradient and inject it with Gaussian noise $Z \sim \mathcal{N}(0, \sigma^2 I_d)$ where $\sigma=10^{-2}$. The learning rate is $\eta =10^{-3}$, $\beta_1 = 0.99$, and $\beta_2=0.999$. Similarly, we integrate our Adam SDE (Eq.~\ref{adp:eq:Adam_SDE}) and that of Malladi (Eq.~\ref{adp:eq:Adam_Malladi_SDE}) with Euler-Maruyama (Algorithm~\ref{app:algo:euler_maruyama}) with $\Delta t = \eta$. Results are averaged over $3$ runs and the shaded areas are the average $\pm$ the standard deviation: Our SDE matches Adam much better.

\paragraph{Transformer on MNIST.} This paragraph refers to the \textit{bottom-left} of Figure~\ref{adp:fig:Adam_SDE_Verification}. The architecture and loss are the same as used above for SignSGD. We run Adam for $2000$ epochs as we calculate the full gradient and inject it with Gaussian noise $Z \sim \mathcal{N}(0, \sigma^2 I_d)$ where $\sigma=10^{-2}$. The learning rate is $\eta =10^{-2}$, $\beta_1 = 0.9$, and $\beta_2=0.99$. Similarly, we integrate our Adam SDE (Eq.~\ref{adp:eq:Adam_SDE}) and that of Malladi (Eq.~\ref{adp:eq:Adam_Malladi_SDE}) with Euler-Maruyama (Algorithm~\ref{app:algo:euler_maruyama}) with $\Delta t = \eta$. Results are averaged over $3$ runs and the shaded areas are the average $\pm$ the standard deviation: Our SDE matches Adam much better.

\paragraph{ResNet on CIFAR-10.} This paragraph refers to the \textit{bottom-right} of Figure~\ref{adp:fig:Adam_SDE_Verification}. The architecture and loss are the same as used above for SignSGD. We run Adam for $2000$ epochs as we calculate the full gradient and inject it with Gaussian noise $Z \sim \mathcal{N}(0, \sigma^2 I_d)$ where $\sigma = 10^{-5}$. The learning rate is $\eta = 10^{-5}$, $\beta_1 = 0.99$, and $\beta_2=0.9999$. Similarly, we integrate our Adam SDE (Eq.~\ref{adp:eq:Adam_SDE}) and that of Malladi (Eq.~\ref{adp:eq:Adam_Malladi_SDE}) with Euler-Maruyama (Algorithm~\ref{app:algo:euler_maruyama}) with $\Delta t = \eta$. Results are averaged over $3$ runs and the shaded areas are the average $\pm$ the standard deviation: Our SDE matches Adam much better.

\subsection{RMSpropW \& AdamW: SDE validations (Figure~\ref{adp:fig:AdamWRMSpropW_SDE_Verification_Quadratic_EmbSaddle}, Figure~\ref{adp:fig:AdamW_RMSpropW_SDE_Verification})}
The settings are exactly the same as those for RMSprop and Adam. The regularization parameter used is always $\theta=0.01$. We observe that our SDEs match the respective algorithm with a good agreement.

\subsection{RMSpropW \& AdamW: insights validation (Figure~\ref{adp:fig:AdamW_RMSpropW_ScalingMoments})} In this subsection, we describe the experiments we run to produce Figure~\ref{adp:fig:AdamW_RMSpropW_ScalingMoments}: The theoretically predicted asymptotic loss value and moments of RMSpropW and AdamW match those empirically found.

\paragraph{Asymptotic loss \& scaling law of AdamW.} This paragraph refers to the \textit{top-left} of Figure~\ref{adp:fig:AdamW_RMSpropW_ScalingMoments}. We optimize the function $f(x) = \frac{x^{\top} H x}{2}$ where $H = \diag(1,3)$. We run AdamW for $20000$ epochs as we calculate the full gradient and inject it with Gaussian noise $Z \sim \mathcal{N}(0, \sigma^2 I_d)$ where $\sigma = 1$. The learning rate is $\eta =0.001$, $\beta_1 = 0.9$, and $\beta_2=0.999$. Experiments are run for both $\theta=1$ and $\theta=4$. The rescaled versions of the algorithms \textit{AdamW R} follow the novel scaling law with $\kappa=2$. \textit{AdamW NR} follows the scaling law but not for $\theta$ which is left unchanged. We plot the evolution of the loss values with the theoretical predictions of Lemma~\ref{adp:lemma:HPSR_Adam}: Results are averaged over $500$ runs.

\paragraph{Asymptotic loss \& scaling law of RMSpropW.} This paragraph refers to the \textit{top-right} of Figure~\ref{adp:fig:AdamW_RMSpropW_ScalingMoments}: The only difference with the previous paragraph is that we use RMSpropW with $\beta=0.999$.

\paragraph{AdamW: the role of the $\beta$s.} This paragraph refers to the \textit{bottom-left} of Figure~\ref{adp:fig:AdamW_RMSpropW_ScalingMoments}. We optimize the function $f(x) = \frac{x^{\top} H x}{2} + \frac{1}{4}\lambda \sum_{i=1}^2 x_i^4 - \frac{\xi}{3}\sum_{i=1}^2 x_i^3$ where $H = \diag(-1,2)$, $\lambda=1$, and $\xi = 0.1$. We run AdamW as we calculate the full gradient and inject it with Gaussian noise $Z \sim \mathcal{N}(0, \sigma^2 I_d)$ where $\sigma=0.1$. The learning rate is $\eta =0.001$, $\theta=0.1$, $\beta_1 \in \{0.99,0.999\}$, and $\beta_2 \in \{0.992,0.996, 0.998\}$: Clearly, three combinations go into a minimum and three go into the other. For each minimum, the three optimizers converge to the same asymptotic loss value independently on the values of $\beta_1$ and $\beta_2$. We argue that $\beta_1$, and $\beta_2$ select the basin and the speed of convergence, not the asymptotic loss value: This is consistent with Lemma~\ref{adp:lemma:HPSR_AdamW_Insights}.

\paragraph{Stationary distribution.} This paragraph refers to the \textit{bottom-right} of Figure~\ref{adp:fig:AdamW_RMSpropW_ScalingMoments}. We optimize the function $f(x) = \frac{x^{\top} H x}{2}$ where $H = \diag(1,3)$. We run Adam for $20000$ epochs as we calculate the full gradient and inject it with Gaussian noise $Z \sim \mathcal{N}(0, \sigma^2 I_d)$ where $\sigma = 0.01$. The learning rate is $\eta =0.001$, $\theta=4$, $\beta = 0.999$, $\beta_1 = 0.9$, and $\beta_2=0.999$. We plot the evolution of the average variances with the theoretical predictions of Lemma~\ref{adp:lemma:RMSpropW_StaDistr} and Lemma~\ref{adp:lemma:AdamW_StaDistr_Insights}: Results are averaged over $100$ runs.

\begin{figure}%
   \centering
    {{\includegraphics[width=0.9\linewidth]{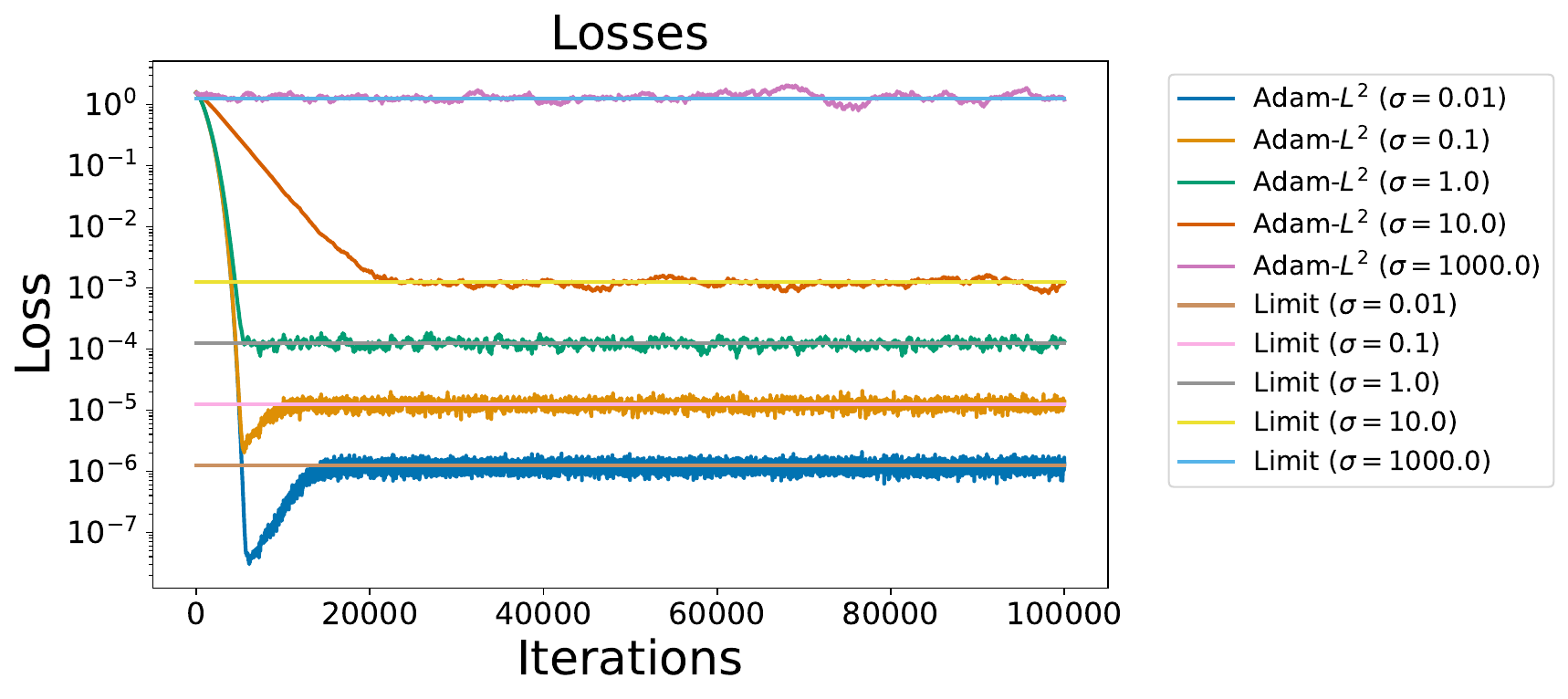} }}%
    \caption{Empirical validation of the bounds for Adam on an $L^2$-regularized loss $f(x) + \frac{\theta\lVert x\rVert_2^2}{2}$. For several levels of noise $\sigma$, we find that our theoretical predictions match the experimental results: The loss levels scale linearly in $\sigma$.}%
    \label{adp:fig:AdamL2_SigmaInfinite}%
\end{figure}

\subsection{Effect of noise - Validation (Figure~\ref{adp:fig:InfiniteSigma} and Figure~\ref{adp:fig:AdamL2_SigmaInfinite})}
In this subsection, we describe the experiments run to produce Figure~\ref{adp:fig:InfiniteSigma} and Figure~\ref{adp:fig:AdamL2_SigmaInfinite}: All bounds on the asymptotic expected loss value for SGD, SignSGD, Adam, and AdamW, and Adam on an $L^2$-regularized loss are perfectly verified.

We optimize the loss $f(x) = \frac{x^{\top} H x}{2}$ where $H = \diag(1,1)$ as we run each optimizer for $100000$ iterations with $\eta = 0.01$. We repeat this procedure five times, one for each $\sigma \in \{0.01, 0.1, 1,10,100 \}$. As we train, we inject noise on the gradient as distributed as $\mathcal{N}(0,\sigma^2 I_d)$. We plot the average loss together with the respective limits predicted by our Lemmas. For each optimizer and each $\sigma$, the average asymptotic loss matches the predicted limit. Therefore, we verify that the loss of SGD scales quadratically in $\sigma$, that of Adam on $f(x)$, Adam on $f(x) + \frac{\theta\lVert x\rVert_2^2}{2}$, and SignSGD scales linearly, and that of AdamW is limited in $\sigma$.

\begin{figure}
    \centering
    \includegraphics[height=0.32\linewidth]{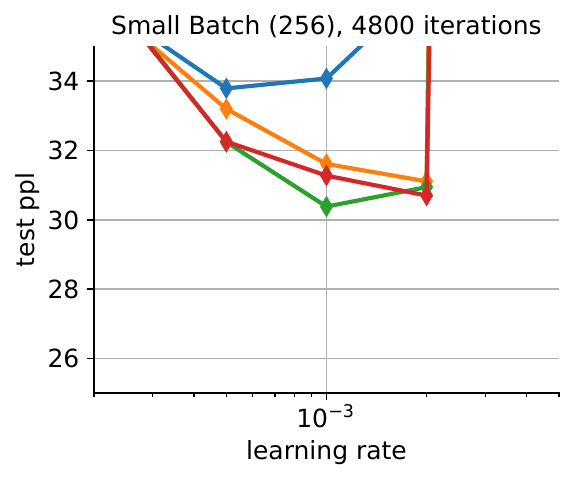}
    \includegraphics[height=0.32\linewidth]{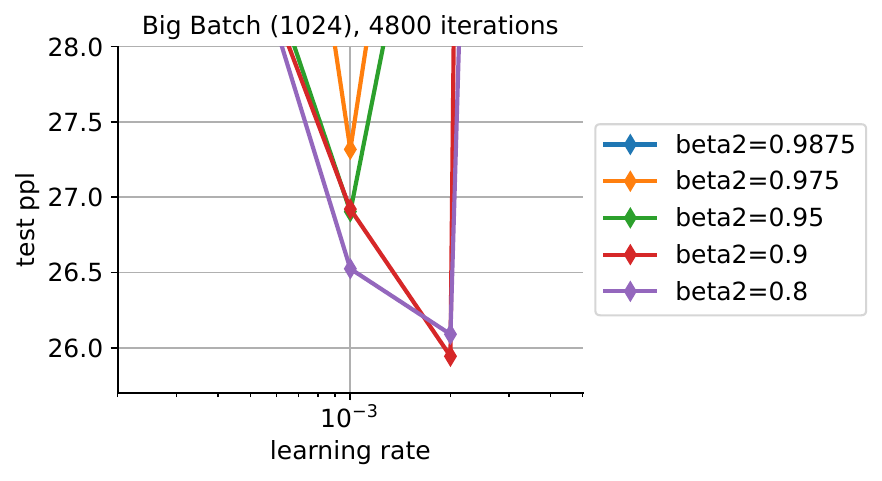}
    \caption{RMSprop Scaling. We first~(left plot) tune at a small batch size~(256) the learning rate and $\beta_2$ simultaneously and report all test perplexity results after cosine decay at 2.5B tokens~(4800 RMSprop steps). For these runs, weight decay is turned off to eliminate confounding factors in this first analysis~(see later Table~\ref{adp:tab:beta_values_reduced}). We then report the results for the same tuning but at a batch size of 1024 sequences. One can clearly see that the optimal learning rate shifts up from $1e-3$ to $2e-3$, as predicted by both ours and \citet{Malladi2022AdamSDE} scalings~(factor $\delta = 4$). The best run in the base setting was with $\beta_2=0.95$. Our rule predicts a scaled up optimal $\beta_2$ with value $1-\sqrt{\delta}(1-\beta_2) = 1-2\times0.5 = 0.9$, while ~\citet{Malladi2022AdamSDE} predicts $1-\delta(1-\beta_2) = 1-4\times 0.5 = 0.8$. The results show that while results are close~(biggest effects in learning rate scaling with $\sqrt{\delta}$), our scaling is slightly more performant.}
    \label{adp:fig:pythia_rms}
\end{figure}

\subsection{Increasing weight decay with the batch size (Figure~\ref{adp:fig:pythia_rms} and Table~\ref{adp:tab:beta_values_reduced})}
\label{adp:sec:wd_batch}

The analysis of \citet{Malladi2022AdamSDE} suggests that, when scaling batch size $B$ by a factor $\delta$, one also has to scale up $(\uparrow)$ the learning rate $\eta$ by a factor $\sqrt\delta$ and scale down $(\downarrow)$ $\beta_1$ to the value $1-\delta(1-\beta_1)$ and $\beta_2$ to the value $1-\delta(1-\beta_2)$. Our SDE analysis confirms similar rules~(Lemma~\ref{adp:lemma:HPSR_AdamW_Insights}) but
\begin{enumerate}
    \item Proposes to scale down \textit{less} $\beta_1$ and $\beta_2$, i.e., as $1-\sqrt{\delta}(1-\beta)$.
    \item Additionally suggests scaling up the decoupled weight decay parameter $\theta$ by a factor $\sqrt{\delta}$.
\end{enumerate} 

We test this in the language modeling setting utilizing a Pythia-like 160M parameter transformer architecture~\citep{pythia} trained on 2.5B and 10B tokens from the SlimPajama dataset. We scale up the batch size by a factor of $\delta=4$ and keep the same number of iterations -- i.e., we have 10B tokens of training in the scaled-up runs. The sequence length in all of our experiments is 2048 tokens. We perform two experiments, and report results in Figure~\ref{adp:fig:pythia_rms} and Table~\ref{adp:tab:beta_values_reduced}:

\textbf{Vanilla experiment.} In Figure~\ref{adp:fig:pythia_rms}, we set $\beta_1,\theta=0$ and study in isolation the effects of scaling the learning rate and $\beta_2$ as the batch size increases. The results clearly indicate that scaling up the learning rate is beneficial when increasing the batch size. In addition, they indicate that our scaling of $\beta_2$ might be slightly preferable compared to the one in~\citet{Malladi2022AdamSDE}.

\textbf{Scaling weight decay.} In Table~\ref{adp:tab:beta_values_reduced} we verify our scaling on AdamW runs~($\beta_1,\theta\ne0$). We operate in a similar regime as Figure~\ref{adp:fig:pythia_rms} and scale 9 distinct configurations at a small batch size to a big batch size using different strategies. Again, results indicate the effectiveness of our strategy.

\textbf{Remark.} While the experiments above show promise, future research is needed to compare better and evaluate strategies. In particular, we noticed that in non-pathological settings, it might be beneficial to not scale down $\beta_1$ with the batch size and to perhaps keep the same learning rate.

\vspace{0.5cm}

\begin{table}
    \centering
    {\small
    \begin{tabular}{llll}
    \midrule
        Baseline& \citep{Malladi2022AdamSDE}& \citep{Malladi2022AdamSDE}& This work, \\
        $B=256, \theta=0.1$ & $B=1024, \theta=0.1$ & $B=1024, \theta=0.2$ & $B=1024, \theta=0.2$ \\
        \midrule
        $\beta_1=0.975$, $\beta_2=0.9875$ & $\beta_1=0.9$, $\beta_2=0.95$ & $\beta_1=0.9$, $\beta_2=0.95$  & $\beta_1=0.95$, $\beta_2=0.975$ \\
        23.5889 & 20.6157 & 20.2158 & \textbf{19.5785} \\
        \addlinespace
        $\beta_1=0.975$, $\beta_2=0.975$ & $\beta_1=0.9$, $\beta_2=0.9$ & $\beta_1=0.9$, $\beta_2=0.9$ & $\beta_1=0.95$, $\beta_2=0.95$ \\
        23.7916 & 20.0463 & 19.7162 & \textbf{19.3467} \\
        \addlinespace

        $\beta_1=0.975$, $\beta_2=0.95$ & $\beta_1=0.9$, $\beta_2=0.8$ & $\beta_1=0.9$, $\beta_2=0.8$ & $\beta_1=0.95$, $\beta_2=0.9$ \\
        23.7461 & 20.0237 & 19.5846 & \textbf{19.2398} \\
        \addlinespace

        $\beta_1=0.95$, $\beta_2=0.9875$ & $\beta_1=0.8$, $\beta_2=0.95$ & $\beta_1=0.8$, $\beta_2=0.95$ & $\beta_1=0.9$, $\beta_2=0.975$ \\
        23.4310 & 22.7750 & 21.3613 & \textbf{20.6354} \\
        \addlinespace

        $\beta_1=0.95$, $\beta_2=0.975$ & $\beta_1=0.8$, $\beta_2=0.9$ & $\beta_1=0.8$, $\beta_2=0.9$ & $\beta_1=0.9$, $\beta_2=0.95$ \\
        23.3911 & 21.4489 & 20.4485 & \textbf{20.2158} \\
        \addlinespace

        $\beta_1=0.95$, $\beta_2=0.95$ & $\beta_1=0.8$, $\beta_2=0.8$ & $\beta_1=0.8$, $\beta_2=0.8$ & $\beta_1=0.9$, $\beta_2=0.9$ \\
        23.4654 & 20.5648 & 20.3054 & \textbf{19.7162} \\
        \addlinespace

        $\beta_1=0.9$, $\beta_2=0.9875$ & $\beta_1=0.6$, $\beta_2=0.95$ & $\beta_1=0.6$, $\beta_2=0.95$ & $\beta_1=0.8$, $\beta_2=0.975$ \\
        25.0240 & 1972.5442 & 185.4383 & \textbf{23.3668} \\
        \addlinespace

        $\beta_1=0.9$, $\beta_2=0.975$ & $\beta_1=0.6$, $\beta_2=0.9$ & $\beta_1=0.6$, $\beta_2=0.9$ & $\beta_1=0.8$, $\beta_2=0.95$ \\
        25.1012 & 646.8980 & 42.6782 & \textbf{21.3613} \\
        \addlinespace

        $\beta_1=0.9$, $\beta_2=0.95$ & $\beta_1=0.6$, $\beta_2=0.8$ & $\beta_1=0.6$, $\beta_2=0.8$ & $\beta_1=0.8$, $\beta_2=0.9$ \\
        23.6411 & 145.7700 & 24.2124 & \textbf{20.4485} \\
        \bottomrule
    \end{tabular}
    }
    \caption{We perform $9$ AdamW base runs at a batch size of $256$ sequences of length $2048$~(first column). A total of $4800$ steps are performed, for a total of $2.5 B$ tokens.  For these runs, we always select a learning rate of $0.004$ and weight decay $\theta$ of $0.1$. We report results~(test perplexity) for 9 different combinations of $\beta_1,\beta_2$. In the three rightmost columns, we scale each setting according either to \citet{Malladi2022AdamSDE} or according to Lemma~\ref{adp:lemma:HPSR_AdamW_Insights}. Since~\cite{Malladi2022AdamSDE} does not give prescriptions on the weight decay value $\theta$, we either scale it as we propose or leave it at $0.1$. Scaled up runs process $4\times$ the number of tokens, i.e., $10B$ tokens: the algorithm performs the same number of steps but with a batch size of $1024$ sequences~(factor 4). Test accuracy results indicate that our scaling is more effective in terms of final test perplexity compared to~\citep{Malladi2022AdamSDE}.}
    \label{adp:tab:beta_values_reduced}
\end{table}

\chapter{Appendix for Chapter~\ref{chap:dp}: Differential Privacy}
\label{app:dp}

\section{Technical Results}

In this section, we introduce some technical results used in the derivation of the SDEs.

\begin{lemma}\label{dp:lem:1}
Let $X \sim \mathcal{N}(\mu, \sigma^2 I_d)$ and fix a tolerance $\epsilon>0$. If $\frac{\norm{\mu}_2^2}{2\sigma^2 (d+2)} < \epsilon$, for $d\rightarrow \infty$, we have that $\mathbb{E}\left(\frac{X}{\lVert X \rVert_2}\right) = \sqrt{\frac{1}{d}} \frac{\mu}{\sigma} + \varepsilon \bigo\left(\frac{1}{d^{3/2}}\right)$.
\end{lemma}

\begin{proof}
Let us remember that if $X \sim \mathcal{N}(\mu, \sigma^2 I_d)$,
\begin{align}
&\mathbb{E}\left(\frac{X}{\lVert X \rVert_2^k}\right)=\frac{\Gamma\left(\frac{d}{2}+1-\frac{k}{2}\right)}{\left(2 \sigma^2\right)^{k / 2} \Gamma\left(\frac{d}{2}+1\right)}{ }_1 F_1\left(\frac{k}{2} ; \frac{d+2}{2} ;-\frac{\norm{\mu}_2^2}{2 \sigma^2}\right) \mu,
\end{align}
 where ${ }_1 F_1(a ; b ; z)$  is Kummer's confluent hypergeometric function. We know that
 \begin{equation}
     \lim_{d \rightarrow \infty}\frac{\Gamma\left(\frac{d}{2}+1-\frac{1}{2}\right)}{ \Gamma\left(\frac{d}{2}+1\right)} \overset{k=1}{\sim} \sqrt{\frac{2}{d}} + \bigo\left(\frac{1}{d^{3/2}}\right).
 \end{equation}
 Let $z=\frac{\norm{\mu}_2^2}{2\sigma^2}$. If $d>z$, by expanding the series, we have
 \begin{equation}\label{dp:eq:hypgeomapprox}
     { }_1 F_1\left(\frac{1}{2} ; \frac{d}{2}+1 ; -z\right) = \sum_{n\ge 0}\frac{a^{(n)}(-z)^n}{b^{(n)}n!} = 1-\frac{z}{d+2} + \bigo\left(\frac{z}{d}\right)^2 < 1-\epsilon.
 \end{equation}
 
 Combining everything together, we obtain $\mathbb{E}\left(\frac{X}{\lVert X \rVert_2}\right) = \sqrt{\frac{1}{d}} \frac{\mu}{\sigma} + \epsilon \bigo\left(\frac{1}{d^{3/2}}\right)$.
\end{proof}

\begin{lemma}\label{dp:cor:gradapprox}
    Let $K(\nu) = \sqrt{\frac{2}{\nu}}\frac{\Gamma\left(\frac{\nu+1}{2}\right)}{\Gamma\left(\frac{\nu}{2}\right)}$ and $X\sim t_\nu(\mu, \sigma^2 I_d)$, for $\nu\ge 1$. Fix a tolerance $\epsilon>0$: If $\frac{\norm{\mu}_2^2}{2\sigma^2 (d+2)} < \epsilon$, for $d\rightarrow \infty$, we have that $\mathbb{E}\left(\frac{X}{\lVert X \rVert_2}\right) = K(\nu)\sqrt{\frac{1}{d}} \frac{\mu}{\sigma} + \epsilon \bigo\left(\frac{1}{d^{3/2}}\right)$.
\end{lemma}

\begin{proof}
    One can write $X = \mu + \frac{\sigma Z}{\sqrt{S/\nu}}$, where $Z\sim \mathcal{N}(0,I_d)$ and $S\sim \chi^2_\nu$ are independent. Define $\tau = \frac{\sigma}{\sqrt{S/\nu}}$, then, conditioning on $S$ and applying Lemma~\ref{dp:lem:1}, we have
    \begin{equation}
        \E \left[\frac{X}{\norm{X}_2}\middle| S\right] = \sqrt{\frac{1}{d}}\frac{\mu}{\tau} + \epsilon \bigo\left(d^{-3/2}\right).
    \end{equation}
    Remembering that $\E[\sqrt{S}] = \sqrt{2}\frac{\Gamma\left(\frac{\nu+1}{2}\right)}{\Gamma\left(\frac{\nu}{2}\right)}$, we have

    \begin{align}
        \E\left[\frac{X}{\norm{X}_2}\right] &= \E_S\left[\left(\sqrt{\frac{1}{d}}\frac{\mu}{\tau} + \epsilon \bigo\left(d^{-3/2}\right)\right)\right]\\
        &= \left(\sqrt{\frac{1}{d}}\frac{\mu}{\sigma\sqrt{\nu}}\E_S[\sqrt{S}] + \epsilon \bigo\left(d^{-3/2}\right)\right)\\
        &= K(\nu)\sqrt{\frac{1}{d}} \frac{\mu}{\sigma} + \epsilon \bigo\left(\frac{1}{d^{3/2}}\right).
    \end{align}
\end{proof}

\begin{figure}[ht!]
    \centering\includegraphics[width=0.5\linewidth]{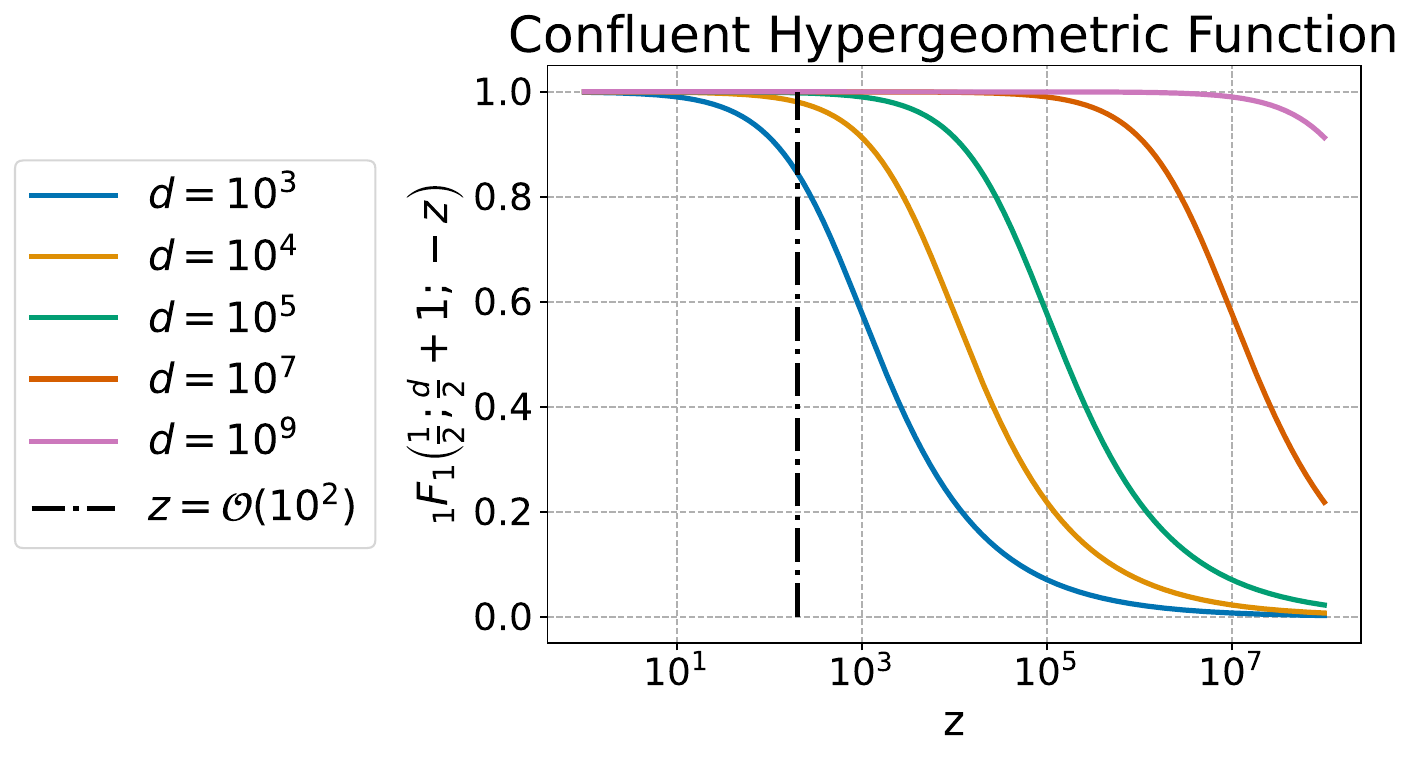}
    \caption{Numerical validation of the approximation used in Equation~\ref{dp:eq:hypgeomapprox}. For several values of $d$, we plot the confluent hypergeometric function as a function of the signal-to-noise ratio $z$. In the realistic range observed in~\citep{Malladi2022AdamSDE}, approximating this function by $1$ is extremely accurate.}
    \label{dp:fig:hypgeom}
\end{figure}

\begin{remark}\label{dp:remark:SNR}
As discussed in the main text, our analysis is based on the following two assumptions:
\begin{enumerate}
\item[i)] The number of trainable parameters is large, specifically $d = \Omega(10^4)$;
\item[ii)] The signal-to-noise ratio satisfies $\frac{\|\nabla f(x)\|_2^2}{2\sigma_\gamma^2} \ll d$.
\end{enumerate}
First, they ensure that the approximation of the confluent hypergeometric function in Equation~\ref{dp:eq:hypgeomapprox} is highly accurate. Second, neither condition is restrictive for modern deep learning models. The dimensionality assumption is trivially satisfied by contemporary architectures, which routinely have millions of parameters. Regarding the second assumption, \citet{Malladi2022AdamSDE} empirically measured the signal-to-noise ratio $\frac{\|\nabla f(x)\|_2^2}{2\sigma_\gamma^2}$ across a wide range of large-scale architectures and datasets, and consistently found values of at most $\bigO(10^2)$. Thus, the regime in which our approximation is valid closely matches the regime observed in practice. This is further supported by our experimental results, which confirm our theoretical predictions across all models and tasks considered in this chapter. In Figure~\ref{dp:fig:hypgeom}, we numerically evaluate the confluent hypergeometric function for varying values of $d$, and show that, for sufficiently large parameter counts, the approximation remains tight throughout the realistic signal-to-noise ratio range reported in~\citep{Malladi2022AdamSDE}.
\end{remark}

\section{Theoretical Framework}\label{dp:sec:Asde}

The weak-approximation machinery used in this appendix is centralized in Appendix~\ref{app:weak_approximation_framework}: the polynomial-growth $\bigO(\eta^p)$ convention is stated in Eq.~\ref{app:eq:polynomial_growth_big_o}, the one-step moment expansion for small-noise SDEs is Lemma~\ref{app:lem:small_noise_sde_moments}, and the local-to-global weak-approximation theorem is Theorem~\ref{app:thm:milstein_moment_matching}.  We briefly recall the definition of $L$-smooth and $\mu$-PL functions and then present our noise assumptions in detail.

\begin{definition}
    A function $f:\R^d\to\R$ is $L$-smooth if it is differentiable and its gradient is $L$-Lipschitz continuous, namely
    \begin{equation}
        \norm{\nabla f(x)-\nabla f(y)}_2\le L\norm{x-y}_2\;\forall x,y.
    \end{equation}
\end{definition}

\begin{definition}
    A function $f:\R^d\to\R$ admitting a global minimum $x^*$ satisfies the Polyak-Lojasiewicz inequality if, for some $\mu>0$ and for all $x\in\R^d$, it holds
    \begin{equation}
        f(x)-f^* \le \frac{1}{2\mu}\norm{\nabla f(x)}_2^2.
    \end{equation}
    In this case, we say that the function $f$ is $\mu$-PL.
\end{definition}

\begin{assumption}\label{dp:ass:Noise}
Assume the \emph{per-example} ($\gamma$ has size $1)$ stochastic gradient admits the decomposition $\nabla f_{\gamma}(x)=\nabla f(x)+Z_{\gamma}(x), $ with centered, approximately isotropic noise $Z_{\gamma}(x)$. In Phase~1 (clipping regime), we model the per-example noise as heavy-tailed, e.g., $Z_{\gamma}(x)\sim \sigma_\gamma\, t_\nu(0,I_d)$, a multivariate Student-$t$ with $\nu$ degrees of freedom (for $\nu=\infty$ we recover the Gaussian case; for $\nu\le 2$ the variance is unbounded). In Phase~2 (non-clipping regime), we consider the mini-batch average $\nabla f_\gamma(x)\coloneqq \frac{1}{B}\sum_{\xi\in\gamma}\nabla f_{\xi}(x)$ and approximate its noise by $ Z_\gamma(x)\coloneqq \nabla f_\gamma(x)-\nabla f(x)\sim \frac{\sigma_\gamma}{\sqrt{B}}\mathcal{N}(0,I_d), $ reflecting the averaging effect of i.i.d. per-sample gradients.
\end{assumption}

\begin{remark}\label{dp:rem:noise}
The distinction between the two phases stems from how per-example clipping alters the effective noise seen by the optimizer. In Phase~2, clipping is inactive and the mini-batch average of i.i.d.\ per-sample gradients admits the usual Gaussian approximation with variance $\sigma_\gamma^2/B$. In Phase~1, clipping is applied \emph{before} the average and the update is driven by normalized/truncated per-example gradients. While averaging still reduces the variance of the \emph{average of clipped directions} by a factor $1/B$, the distributional shape is governed by the per-example gradient law and can deviate substantially from Gaussian. We therefore model the per-example noise with a multivariate Student-$t$, which captures heavy tails and yields tractable expressions, while recovering the Gaussian case as $\nu\to\infty$.
\end{remark}

\subsection{DP-SGD}\label{dp:app:dpsgd}

This subsection provides the formal derivation of the SDE model for DP-SGD (Theorem~\ref{dp:thm:sdesgd}), together with the formal versions of the loss and gradient-norm bounds used in the main text (Theorems~\ref{dp:thm:lossbound_sgd_formal} and~\ref{dp:thm:gradbound_sgd_formal}) and the quadratic stationary distribution (Theorem~\ref{dp:thm:statdistr_sgd_formal}).

\paragraph{Idealized clipping regimes vs.\ the mixed regime.} Following the exposition in Section~\ref{dp:sec:dpsgd}, we first analyze two idealized per-iteration regimes to make the dependence on the privacy budget $\varepsilon$ explicit: (i) \emph{fully-clipped regime} (``Phase~1''), where all sampled per-example gradients exceed the clipping threshold and the update is dominated by normalized directions with magnitude on the order of~$C$; and (ii) \emph{unclipped regime} (``Phase~2''), where clipping is inactive and the update reduces to a standard noisy gradient step. These two regimes are used only to isolate how clipping changes the drift and diffusion terms. The fully realistic \emph{mixed} case, where clipped and unclipped samples coexist within each mini-batch, is handled separately in Section~\ref{dp:sec:mixedsgd} (Theorem~\ref{dp:thm:mixed_phase_L_smooth}).

\begin{theorem}\label{dp:thm:sdesgd}
    Let $0<\eta<1$, $\tau>0$ and set $T=\floor{\tau/\eta}$ and $K(\nu) = \sqrt{\frac{2}{\nu}}\frac{\Gamma\left(\frac{\nu+1}{2}\right)}{\Gamma\left(\frac{\nu}{2}\right)}$. Let $x_k\in\R^d$ denote a sequence of DP-SGD iterations defined in Eq.~\ref{dp:eq:dpsgd}. Under Assumption~\ref{dp:ass:Noise}, let $X_t$ be the solution of the following SDEs with initial condition $X_0=x_0$:

$\bullet$ Phase~1:
    \begin{equation}\label{dp:eq:sdedpsgd-ph1}
        d X_t = - \frac{CK(\nu)}{\sigma_\gamma\sqrt{d}}\nabla f(X_t) dt + \sqrt{\eta}\sqrt{\Bar{\Sigma}(X_t)}dW_t,
    \end{equation}
    where $\Bar{\Sigma}(x)=\frac{C^2}{B}\left(\E_{\xi}\left[\frac{\nabla f_{\xi}(x)\nabla f_{\xi}(x)^\top}{\norm{\nabla f_{\xi}(x)}_2^2}\right]-\frac{K(\nu)^2}{\sigma_\gamma^2 d}\nabla f(x)\nabla f(x)^\top\right) + \frac{C^2\sigma_{DP}^2}{B^2} I_d$.

$\bullet$ Phase~2:
    \begin{equation}\label{dp:eq:sdedpsgd-ph2}
        dX_t = -\nabla f(X_t) dt + \sqrt{\eta}\sqrt{\Bar{\Sigma}(X_t)}dW_t,
    \end{equation}    
    where $\Bar{\Sigma}(x) = \left(\frac{\sigma_\gamma^2}{B}+\frac{C^2\sigma_{DP}^2}{B^2}\right) I_d$.

    Then, Eq.~\ref{dp:eq:sdedpsgd-ph1} and Eq.~\ref{dp:eq:sdedpsgd-ph2} are an order $1$ approximation of the discrete update of Phase~1 and Phase~2 of DP-SGD, respectively.
\end{theorem}

\begin{proof}
$\bullet$ Phase~1: Let $Z_{DP}\sim\mathcal{N}\left(0,\frac{C^2\sigma_{DP}^2}{B^2}I_d\right)$ be the differentially private noise injected via the Gaussian mechanism and denote with $\Bar{\Delta} = x_1-x$ the one-step increment for Phase~1. In the fully-clipped regime, each sampled per-example gradient is clipped to norm $C$, hence
\begin{equation}
    \Bar{\Delta}=-\eta\left(\frac{C}{B}\sum_{\xi\in\gamma}\frac{\nabla f_{\xi}(x)}{\lVert \nabla f_{\xi}(x)\rVert_2}+Z_{DP}\right).
\end{equation}
Applying Lemma~\ref{dp:cor:gradapprox} with tolerance $\epsilon=\eta$ and by linearity of expectation we have
\begin{align}
    \E[\Bar{\Delta}]
    &= -\eta\, C\,\E_{\xi}\left[\frac{\nabla f_{\xi}(x)}{\lVert \nabla f_{\xi}(x)\rVert_2}\right]
    = -\eta \frac{C K(\nu)}{\sigma_\gamma \sqrt{d}}\nabla f(x) + \bigo(\eta^2).
\end{align}

To compute the covariance, define $Y_{\xi}(x)\coloneqq \frac{\nabla f_{\xi}(x)}{\lVert \nabla f_{\xi}(x)\rVert_2}$ and $u_\gamma(x)\coloneqq \frac{1}{B}\sum_{\xi\in\gamma}Y_{\xi}(x)$. Since the samples in $\gamma$ are i.i.d.\ conditional on $x$, we have $\Cov(u_\gamma)=\frac{1}{B}\Cov(Y_{\xi})$, and $u_\gamma$ is independent of $Z_{DP}$. Therefore
\begin{align}
    \Cov(\Bar{\Delta})
    &= \eta^2\left(\Cov(Cu_\gamma(x))+\Cov(Z_{DP})\right) + \bigo(\eta^4)\\
    &= \eta^2\left(\frac{C^2}{B}\Cov\!\left(Y_{\xi}(x)\right)+\frac{C^2\sigma_{DP}^2}{B^2} I_d\right) + \bigo(\eta^4)\\
    &= \eta^2\left(\frac{C^2}{B}\E_{\xi}\left[\frac{\nabla f_{\xi}(x)\nabla f_{\xi}(x)^\top}{\lVert \nabla f_{\xi}(x)\rVert_2^2}\right]
    -\frac{C^2 K(\nu)^2}{B\sigma_\gamma^2 d}\nabla f(x)\nabla f(x)^\top + \frac{C^2\sigma_{DP}^2}{B^2} I_d\right)+ \bigo(\eta^4).
\end{align}

Define now
\begin{align}
    b(x) &\coloneqq -\frac{C K(\nu)}{\sigma_\gamma \sqrt{d}}\nabla f(x)\\
    \Bar{\Sigma}(x) &\coloneqq \frac{C^2}{B}\left(\E_{\xi}\left[\frac{\nabla f_{\xi}(x)\nabla f_{\xi}(x)^\top}{\lVert \nabla f_{\xi}(x)\rVert_2^2}\right]
    -\frac{K(\nu)^2}{\sigma_\gamma^2 d}\nabla f(x)\nabla f(x)^\top\right)+ \frac{C^2\sigma_{DP}^2}{B^2} I_d.
\end{align}
Then, from Lemma~\ref{app:lem:small_noise_sde_moments} and Theorem~\ref{app:thm:milstein_moment_matching} the claim follows.

$\bullet$ Phase~2: Following the same steps as above, one obtains:
\begin{equation}
    \E[\Bar{\Delta}] = -\eta \E_{\gamma,DP}\left[\nabla f_\gamma(x)+Z_{DP}\right] = -\eta \nabla f(x),
\end{equation}
and
\begin{align}
    \Cov(\Bar{\Delta}) &= \eta^2 \E\left[\left(\nabla f_\gamma(x) + Z_{DP} - \nabla f(x)\right)\left(\nabla f_\gamma(x) + Z_{DP} - \nabla f(x)\right)^\top\right]\\
    &= \eta^2 \E\left[(\nabla f_\gamma(x) - \nabla f(x))(\nabla f_\gamma(x)-\nabla f(x))^\top\right] + \eta^2\frac{C^2\sigma_{DP}^2}{B^2} I_d\\
    &= \eta^2\left(\frac{\sigma_\gamma^2}{B} + \frac{C^2\sigma_{DP}^2}{B^2}\right)I_d.
\end{align}
Define
\begin{align}
    b(x) &\coloneqq -\nabla f(x);\\
    \Bar{\Sigma}(x) &\coloneqq \left(\frac{\sigma_\gamma^2}{B} + \frac{C^2\sigma_{DP}^2}{B^2}\right)I_d;
\end{align}
Finally, from Lemma~\ref{app:lem:small_noise_sde_moments} and Theorem~\ref{app:thm:milstein_moment_matching} the claim follows.
\end{proof}

\begin{theorem}\label{dp:thm:lossbound_sgd_formal}
Let $f$ be $L$-smooth and $\mu$-PL. Then, for $t\in[0,\tau]$, we have that
    
$\bullet$ Phase~1, i.e., when the gradient is clipped, the loss satisfies:
    \begin{equation}
        \E[f(X_t)] \lesssim 
        f(X_0) 
        e^{-\frac{{\mu} C}{{\sigma_\gamma} \sqrt{d}} t}
        + \left( 1 - e^{- \frac{{\mu} C}{{\sigma_\gamma} \sqrt{d}} t} \right) 
        \frac{T\eta  d^{\frac{3}{2}}  L C \sigma_\gamma }{\mu} 
        \left(\frac{\varepsilon^2}{B d T} +  \frac{\Phi^2}{B^2}\right) \frac{1}{\varepsilon^2};
    \end{equation}

$\bullet$ Phase~2, i.e., when the gradient is \textit{not} clipped, the loss satisfies:
    \begin{equation}
        \E[f(X_t)] \lesssim {f(X_0)} e^{-\mu  t} + \left( 1 -e^{-\mu  t}\right) \frac{T \eta d L}{\mu}\left(\frac{\varepsilon^2{\sigma_\gamma}^2}{BT} + C^2\frac{\Phi^2}{B^2}\right)\frac{1}{\varepsilon^2}.
    \end{equation}

\end{theorem}

\begin{proof}
        
$\bullet$ Phase~1: By construction we have
\begin{equation}
    \Tr\left(\Bar{\Sigma}(x)\right) \le \frac{C^2}{B}+d\frac{C^2\sigma_{DP}^2}{B^2}.
\end{equation}
Since $f$ is $\mu$-PL and $L$-smooth it follows that $2\mu f(x)\le \norm{\nabla f(x)}_2^2$ and $\nabla^2 f(x)\preceq L I_d$. Hence, by applying the It\^o formula we have
\begin{align}
    df(X_t)&= -\frac{CK(\nu)}{\sigma_\gamma\sqrt{d}}\norm{\nabla f(X_t)}_2^2 dt + \frac{\eta}{2}\Tr\left(\nabla^2 f(X_t)\Bar{\Sigma}(X_t)\right)dt + \bigo(\text{Noise})\\
    &\le -2\mu\frac{CK(\nu)}{\sigma_\gamma\sqrt{d}}f(X_t)dt + \frac{\eta d L}{2}\left(\frac{C^2}{B d}+\frac{C^2\sigma_{DP}^2}{B^2}\right)dt + \bigo(\text{Noise}).
\end{align}
Therefore,
\begin{equation}
    \E[f(X_t)]\le f(X_0)e^{-2\mu\frac{K(\nu) C}{ \sigma_\gamma \sqrt{d}}t} + \left(1-e^{-2\mu\frac{K(\nu) C}{ \sigma_\gamma \sqrt{d}}t}\right)\frac{\eta d^{\frac{3}{2}} L  \sigma_\gamma}{4\mu C K(\nu) }\left(\frac{C^2}{B d}+\frac{C^2\sigma_{DP}^2}{B^2}\right).
\end{equation} 
Let us now remind that
\begin{equation}
    \sigma_{DP} = \frac{q \sqrt{T \log(1/\delta)}}{\varepsilon},
\end{equation}
then
\begin{equation}
    \E[f(X_t)]\le f(X_0)e^{-2\mu\frac{K(\nu) C}{ \sigma_\gamma \sqrt{d}}t} + \left(1-e^{-2\mu\frac{K(\nu) C}{ \sigma_\gamma \sqrt{d}}t}\right)\frac{\eta d^{\frac{3}{2}} L C \sigma_\gamma}{4\mu K(\nu) }\left(\frac{1}{B d}+\frac{ T q^2 \log(1/\delta)}{B^2\varepsilon^2}\right).
\end{equation} 
        
$\bullet$ Phase~2: Similarly to Phase~1, we have
\begin{equation}
    \Tr\left(\Bar{\Sigma}(x)\right) = d\left(\frac{\sigma_\gamma^2}{B}+\frac{C^2\sigma_{DP}^2}{B^2}\right).
\end{equation}
Again using the fact that $f$ is $\mu$-PL and $L$-smooth and by applying the It\^o formula, one obtains
\begin{align}
    df(X_t) &\le -\norm{\nabla f(X_t)}_2^2dt + \frac{\eta d L}{2}\left(\frac{\sigma_\gamma^2}{B}+\frac{C^2\sigma_{DP}^2}{B^2}\right) + \bigo(\text{Noise}),
\end{align}
from which we have
\begin{equation}
    \E[f(X_t)]\le f(X_0)e^{-2\mu t} + \left(1-e^{-2\mu t}\right)\frac{\eta d L}{4\mu}\left(\frac{\sigma_\gamma^2}{B} + \frac{C^2\sigma_{DP}^2}{B^2}\right).
\end{equation}
Hence, by expanding $\sigma_{DP}$
\begin{equation}
    \E[f(X_t)]\le f(X_0)e^{-2\mu t} + \left(1-e^{-2\mu t}\right)\frac{\eta d L}{4\mu}\left(\frac{\sigma_\gamma^2}{B} + \frac{C^2 q^2 T\log(1/\delta)}{B^2\varepsilon^2}\right).
\end{equation}
    
Finally, let $\Phi = q \sqrt{\log(1/\delta)}$ and suppress all problem-independent constants, such as $2,\pi, K(\nu)$, to obtain the claim.
    
\end{proof}

\begin{theorem}\label{dp:thm:gradbound_sgd_formal}
    Let $f$ be $L$-smooth and define
    \begin{equation}\label{dp:eq:Ks-sgd}
        K_1 \coloneqq \max \left\{1, \frac{\sigma_\gamma \sqrt{d}}{CK(\nu)}\right\} \quad \text{ and }\quad K_2 \coloneqq \max \left\{\frac{C^2}{B d}, \frac{\sigma_\gamma^2}{B}\right\}.
    \end{equation}

    then

    \begin{equation}
        \E \left[ \lVert \nabla f(X_{\Tilde{t}}) \rVert_2^2 \right] \lesssim K_1\left(\frac{f(X_0)}{\eta T}+ \frac{\eta d L}{2} \left(K_2+\frac{C^2 \left(\frac{q}{B}\right)^2 T \log(1/\delta)}{\varepsilon^2}\right)\right),
    \end{equation}
    
    where $\Tilde{t}\sim \mathrm{Unif}(0,\tau)$.
\end{theorem}

\begin{proof}
    Since $f$ is $L$-smooth and by applying the It\^o formula to Phase~1 we have:
    \begin{align}
        df(X_t) &\le - \frac{CK(\nu)}{\sigma_\gamma \sqrt{d}}\norm{\nabla f(X_t)}_2^2 dt + \frac{\eta}{2}\Tr\left(L\Bar{\Sigma}(X_t)\right)dt + \bigo(\text{Noise})\\
        &\le - \frac{CK(\nu)}{\sigma_\gamma \sqrt{d}}\norm{\nabla f(X_t)}_2^2 dt + \frac{\eta d L}{2}\left(\frac{C^2}{B d}+\frac{C^2\sigma_{DP}^2}{B^2}\right)dt + \bigo(\text{Noise}).
    \end{align}
    Similarly, in Phase~2 we obtain
    \begin{align}
        df(X_t)&\le -\norm{\nabla f(X_t)}_2^2 dt + \frac{\eta}{2}\Tr\left(L\Bar{\Sigma}(X_t)\right)dt +\bigo(\text{Noise})\\
        &\le -\norm{\nabla f(X_t)}_2^2 dt + \frac{\eta d L}{2}\left(\frac{\sigma_\gamma^2}{B} + \frac{C^2\sigma_{DP}^2}{B^2}\right) dt + \bigo(\text{Noise}).
    \end{align}

    Let $K_1$ and $K_2$ as in Eq.~\ref{dp:eq:Ks-sgd}. Then, by integrating and taking the expectation, we have
    \begin{align}
        &\E\int_0^\tau\norm{\nabla f(X_t)}_2^2dt\le K_1\left(f(X_0)-f(X_\tau)+ \frac{\tau\eta d L}{2} \left(K_2+\frac{C^2\sigma_{DP}^2}{B^2}\right)\right)\\
        \Longrightarrow & \E\int_0^\tau\frac{1}{\tau}\norm{\nabla f(X_t)}_2^2dt\le K_1\left(\frac{f(X_0)-f(X_\tau)}{\tau}+ \frac{\eta d L}{2} \left(K_2+\frac{C^2\sigma_{DP}^2}{B^2}\right)\right)\\
        \Longrightarrow & \E\left[\norm{\nabla f(X_{\Tilde{t}})}_2^2\right]\le K_1\left(\frac{2\varepsilon^2(f(X_0)-f(X_\tau))+\eta^2 dLTK_2}{2\eta T} + \frac{\eta dLTC^2 q^2\log(1/\delta)}{B^2}\right)\frac{1}{\varepsilon^2},\nonumber
    \end{align}
    where the last step follows from the Law of the Unconscious Statistician and $\Tilde{t}\sim \mathrm{Unif}(0,\tau)$. Finally, by suppressing problem-independent constants, $2,\pi$, we obtain the claim.
    
\end{proof}

\subsubsection{Mixed-Phase Gradient Bound}\label{dp:sec:mixedsgd}

In this section, we extend the two-phase SDE derivation to a single mixed setting. This is important because, at any point during training, some per-example gradients may exceed the clipping threshold while others remain below it. We show that in this scenario the same bound holds as in Theorem~\ref{dp:thm:gradbound_sgd_formal}, where it was previously derived under a worst-case approach.

\begin{theorem}\label{dp:thm:mixed_phase_L_smooth}
Let $f:\mathbb{R}^d\to\mathbb{R}$ be $L$-smooth. Then, we can write the SDE of DP-SGD as

\begin{equation}
    dX_t = b_{\mathrm{mix}}(X_t)\,dt + \sqrt{\eta}\,\Sigma_{\mathrm{mix}}(X_t)^{1/2}dW_t,
\end{equation}

where the drift and covariance satisfy, for all $x$,

\begin{equation}
    \langle \nabla f(x), b_{\mathrm{mix}}(x)\rangle \le -\frac{1}{K_1}\|\nabla f(x)\|^2,
\end{equation}

\begin{equation}
    \Tr\Sigma_{\mathrm{mix}}(x) \le d\left(K_2 + \frac{C^2\sigma_{\mathrm{DP}}^2}{B^2}\right),
\end{equation}

where $K_1,\, K_2$ are defined in Equation~\ref{dp:eq:Ks-sgd}. Therefore, for $\tilde t\sim\mathrm{Unif}(0,\tau)$,

\begin{equation}
    \E\norm{\nabla f(X_{\tilde t})}_2^2 \le K_1\left(\frac{f(X_0)}{\eta T} + \frac{\eta dL}{2}\left(K_2 + \frac{C^2\sigma_{\mathrm{DP}}^2}{B^2}\right) \right),
\end{equation}

i.e., the same $L$-smooth convergence bound as in Theorem~\ref{dp:thm:gradbound_sgd_formal} holds for \emph{any mixture} of clipped and unclipped samples in each mini-batch.
\end{theorem}

\begin{proof}
We proceed in three steps: i) drift under mixed clipping, ii) covariance under mixed clipping using an explicit decomposition of $G_k$ into clipped and unclipped parts, and iii) It\^o's formula and the final bound.

$\bullet$ Step 1: Drift of the mixed batch. The DP-SGD update can be written as

\begin{equation}
    x_{k+1} = x_k - \eta\left(G_k + \frac{1}{B}Z_{\mathrm{DP}}\right),
    \quad\text{where}\quad
    G_k := \frac{1}{B}\sum_{i\in\gamma_k} \mathcal{C}[\nabla f_i(x_k)].
\end{equation}

Let
\begin{equation}\label{dp:eq:pkandauxiliary}
    S_{1,k} := \{ i\in\gamma_k : \|\nabla f_i(x_k)\|\ge C\},\qquad
    S_{2,k} := \{ i\in\gamma_k : \|\nabla f_i(x_k)\|< C\},
\end{equation}
\begin{equation}
    B_k := |S_{1,k}|,\qquad p_k := \frac{B_k}{B}\in[0,1].
\end{equation}

Intuitively, $p_k$ represents the probability of a sample being in Phase~1. Define the per-sample contributions
\begin{equation}
    Y_i := C(\nabla f_i(x_k)),\quad i\in S_{1,k},\qquad
    X_i := \nabla f_i(x_k),\quad i\in S_{2,k},
\end{equation}

and the corresponding batch averages
\begin{equation}
    g_k^{(1)} := \frac{1}{B}\sum_{i\in S_{1,k}} Y_i,\qquad
    g_k^{(2)} := \frac{1}{B}\sum_{i\in S_{2,k}} X_i,
\end{equation}

so that
\begin{equation}
    G_k = g_k^{(1)} + g_k^{(2)}.
\end{equation}

In the same way as in the proof of Theorem~\ref{dp:thm:sdesgd}, we have that
\begin{equation}
    \mathbb{E}[Y_i] = a_1 \nabla f(x_k),
    \qquad
    a_1 := \frac{C K(\nu)}{\sigma_\gamma\sqrt{d}},
\end{equation}

and
\begin{equation}
    \mathbb{E}[X_i] = \nabla f(x_k).
\end{equation}

Conditioned on the sets $S_{1,k}, S_{2,k}$, the $Y_i$ are i.i.d.\ over $S_{1,k}$ and the $X_i$ are i.i.d.\ over $S_{2,k}$, so
\begin{equation}
    \mathbb{E}[g_k^{(1)} \mid S_{1,k}]
    = \frac{1}{B}\sum_{i\in S_{1,k}}\E[Y_i]
    = \frac{B_k}{B}\E[Y_i] = p_k a_1 \nabla f(x_k),
\end{equation}
\begin{equation}
    \mathbb{E}[g_k^{(2)} \mid S_{2,k}]
    = \frac{1}{B}\sum_{i\in S_{2,k}}\E[X_i]
    = \frac{B-B_k}{B}\E[X_i] = (1-p_k)\nabla f(x_k).
\end{equation}

Thus
\begin{equation}
    \mathbb{E}[G_k \mid S_{1,k},S_{2,k}]
    = p_k a_1\nabla f(x_k) + (1-p_k)\nabla f(x_k).
\end{equation}

Recall the definition of $K_1$ from Equation~\ref{dp:eq:Ks-sgd}
\begin{equation}
    K_1 := \max\left\{1,\;\frac{\sigma_\gamma\sqrt{d}}{C K(\nu)}\right\}.
\end{equation}

Then, it holds $a_1 = C K(\nu)/(\sigma_\gamma\sqrt{d})\ge 1/K_1$ and $a_2\coloneqq1\ge 1/K_1$. Since $a_{\mathrm{mix}}(p_k)$ is a convex combination of $a_1$ and $a_2$,
\begin{equation}
    a_{\mathrm{mix}}(p_k) = p_k a_1 + (1-p_k)a_2
    \ge \min\{a_1,a_2\}
    \ge \frac{1}{K_1}
    \qquad\forall\,p_k\in[0,1].
\end{equation}

Therefore, the drift in the SDE limit satisfies
\begin{equation}
    b_{\mathrm{mix}}(x) = -a_{\mathrm{mix}}(p(x))\,\nabla f(x),
    \qquad
    \langle \nabla f(x), b_{\mathrm{mix}}(x)\rangle
    \le -\frac{1}{K_1}\|\nabla f(x)\|^2.
\end{equation}

$\bullet$ Step 2: Covariance of the mixed batch. We now compute the gradient noise covariance and show it is a convex combination of the pure-phase covariances, which are already derived in Theorem~\ref{dp:thm:sdesgd}. Define the centered contributions
\begin{equation}
    U_i := Y_i - \E[Y_i],\quad i\in S_{1,k},\qquad
    V_j := X_j - \E[X_j],\quad j\in S_{2,k}.
\end{equation}

Then
\begin{equation}
    g_k^{(1)} - \mathbb{E}[g_k^{(1)}\mid S_{1,k}]
    = \frac{1}{B}\sum_{i\in S_{1,k}} U_i, \qquad
    g_k^{(2)} - \mathbb{E}[g_k^{(2)}\mid S_{2,k}]
    = \frac{1}{B}\sum_{j\in S_{2,k}} V_j.
\end{equation}

Hence
\begin{equation}
    G_k - \mathbb{E}[G_k\mid S_{1,k},S_{2,k}]
    = \frac{1}{B}\sum_{i\in S_{1,k}} U_i
    + \frac{1}{B}\sum_{j\in S_{2,k}} V_j.
\end{equation}

Let
\begin{equation}
    \Sigma_1^{\mathrm{single}}(x_k) := \Cov(Y_i) = \Cov(U_i),
    \qquad
    \Sigma_2^{\mathrm{single}}(x_k) := \Cov(X_j) = \Cov(V_j).
\end{equation}
be the covariances of a single data-point. Conditioned on the sets $S_{1,k},S_{2,k}$, the random vectors $\{U_i : i\in S_{1,k}\}$ and $\{V_j : j\in S_{2,k}\}$ are independent and zero-mean. Thus
\begin{align}
    \Cov\left(G_k \mid S_{1,k}, S_{2,k}\right)
    &= \Cov\left(
    \frac{1}{B}\sum_{i\in S_{1,k}} U_i
    + \frac{1}{B}\sum_{j\in S_{2,k}} V_j
    \,\Big|\, S_{1,k},S_{2,k}
    \right) \\
    &= \frac{1}{B^2}\,\Cov\left(\sum_{i\in S_{1,k}} U_i\right)
    + \frac{1}{B^2}\,\Cov\left(\sum_{j\in S_{2,k}} V_j\right),
\end{align}

where cross terms vanish by independence. Using i.i.d.\ within each group, we have
\begin{equation}
    \Cov\left(\sum_{i\in S_{1,k}} U_i\right)
    = B_k\,\Sigma_1^{\mathrm{single}}(x_k),
    \qquad
    \Cov\left(\sum_{j\in S_{2,k}} V_j\right)
    = (B-B_k)\,\Sigma_2^{\mathrm{single}}(x_k),
\end{equation}

therefore
\begin{equation}
    \Sigma_{\mathrm{grad}}(x_k; S_{1,k},S_{2,k})
    \coloneqq \Cov(G_k \mid x_k, S_{1,k}, S_{2,k})
    = \frac{B_k}{B^2}\Sigma_1^{\mathrm{single}}(x_k)
     + \frac{B-B_k}{B^2}\Sigma_2^{\mathrm{single}}(x_k).
\end{equation}

Since $p_k = B_k/B$ and $1-p_k = (B-B_k)/B$, we obtain
\begin{equation}
    \Sigma_{\mathrm{grad}}(x_k; S_{1,k},S_{2,k})
    = \frac{p_k}{B}\,\Sigma_1^{\mathrm{single}}(x_k)
     + \frac{1-p_k}{B}\,\Sigma_2^{\mathrm{single}}(x_k).
\label{dp:eq:Sigma-grad-mixture}
\end{equation}

In the pure-phase SDEs of Theorem~\ref{dp:thm:sdesgd}, the \emph{batch-level} (gradient and DP) covariances are given by
\begin{equation}
    \Sigma_1(\bar x)
    = \frac{1}{B}\Sigma_1^{\mathrm{single}}( x)
    + \frac{C^2\sigma_{\mathrm{DP}}^2}{B^2}I_d,
    \qquad
    \Sigma_2(\bar x)
    = \frac{1}{B}\Sigma_2^{\mathrm{single}}( x)
    + \frac{C^2\sigma_{\mathrm{DP}}^2}{B^2}I_d.
\end{equation}

From \eqref{dp:eq:Sigma-grad-mixture}, the \emph{gradient} part of the mixed-phase covariance is
\begin{equation}
    \Sigma_{\mathrm{grad}}(x_k; S_{1,k},S_{2,k})
    = p_k\left(\Sigma_1(x_k) - \frac{C^2\sigma_{\mathrm{DP}}^2}{B^2}I_d\right)
    + (1-p_k)\left(\Sigma_2(x_k) - \frac{C^2\sigma_{\mathrm{DP}}^2}{B^2}I_d\right).
\end{equation}

Adding the DP noise term $\frac{C^2\sigma_{\mathrm{DP}}^2}{B^2}I_d$ back in, the \emph{full} covariance of the DP-SGD increment in the mixed batch is
\begin{align}
    \Sigma_{\mathrm{mix}}(x_k; S_{1,k},S_{2,k})
    &= \Sigma_{\mathrm{grad}}(x_k; S_{1,k},S_{2,k})
      + \frac{C^2\sigma_{\mathrm{DP}}^2}{B^2}I_d \\
    &= p_k\,\Sigma_1(x_k) + (1-p_k)\,\Sigma_2(x_k).
\label{dp:eq:Sigma-mix-mixture}
\end{align}

Thus, at the SDE level, the mixed-phase covariance is exactly a convex combination of the pure-phase covariances $\Sigma_1$ and $\Sigma_2$. From Theorem~\ref{dp:thm:lossbound_sgd_formal}, we have the trace bounds
\begin{equation}
    \Tr\Sigma_1(\bar x) \le \frac{C^2}{B} + d\,\frac{C^2\sigma_{\mathrm{DP}}^2}{B^2},
\end{equation}
\begin{equation}
    \Tr\Sigma_2(\bar x)
    = d\left(\frac{\sigma_\gamma^2}{B}
    + \frac{C^2\sigma_{\mathrm{DP}}^2}{B^2}\right).
\end{equation}

Let $K_2$ as in Equation~\ref{dp:eq:Ks-sgd} we can write, for $r\in\{1,2\}$,
\begin{equation}
    \Tr\Sigma_r(\bar x) \le d\left(K_2 + \frac{C^2\sigma_{\mathrm{DP}}^2}{B^2}\right).
\end{equation}

Using \eqref{dp:eq:Sigma-mix-mixture}, for any $p_k\in[0,1]$,
\begin{equation}
    \Tr\Sigma_{\mathrm{mix}}(x_k)
    = p_k\,\Tr\Sigma_1(x_k)
     + (1-p_k)\,\Tr\Sigma_2(x_k)
    \le d\left(K_2 + \frac{C^2\sigma_{\mathrm{DP}}^2}{B^2}\right).
\end{equation}
Hence, the mixed-phase covariance satisfies exactly the same worst-case trace bound as the pure-phase covariances.

$\bullet$ Step 3: It\^o bound and convergence. Finally, we can rewrite the SDE of DP-SGD as follows:
\begin{equation}
    dX_t
    = b_{\mathrm{mix}}(X_t)\,dt
     + \sqrt{\eta}\,\Sigma_{\mathrm{mix}}(X_t)^{1/2}dW_t,
\end{equation}

where, for all $x$,
\begin{equation}
    \langle \nabla f(x), b_{\mathrm{mix}}(x)\rangle
    \le -\frac{1}{K_1}\,\|\nabla f(x)\|^2,
\end{equation}
\begin{equation}
    \Tr\Sigma_{\mathrm{mix}}(x)
    \le d\left(K_2 + \frac{C^2\sigma_{\mathrm{DP}}^2}{B^2}\right).
\end{equation}

Since $f$ is $L$-smooth, $\nabla^2 f(x)\preceq L I_d$. By It\^o's formula,
\begin{equation}
    df(X_t)
    = \langle \nabla f(X_t), b_{\mathrm{mix}}(X_t)\rangle\,dt
     + \frac{\eta}{2}\Tr\left(\nabla^2 f(X_t)\Sigma_{\mathrm{mix}}(X_t)\right)\,dt
     + \bigo(\text{Noise}).
\end{equation}

Using the drift and covariance bounds,
\begin{equation}
    df(X_t)
    \le -\frac{1}{K_1}\,\|\nabla f(X_t)\|_2^2\,dt
     + \frac{\eta dL}{2}\left(K_2 + \frac{C^2\sigma_{\mathrm{DP}}^2}{B^2}\right)dt
     + \bigo(\text{Noise}).
\end{equation}
Integrating from $0$ to $\tau := \eta T$,
\begin{equation}
    f(X_\tau) - f(X_0)
    \le -\frac{1}{K_1}\int_0^\tau \|\nabla f(X_t)\|_2^2\,dt
     + \frac{\eta dL}{2}\left(K_2 + \frac{C^2\sigma_{\mathrm{DP}}^2}{B^2}\right)\tau
     + \bigo(\text{Noise}).
\end{equation}

Rearranging,
\begin{equation}
    \frac{1}{K_1}\int_0^\tau \|\nabla f(X_t)\|_2^2\,dt
    \le f(X_0) - f(X_\tau)
     + \frac{\eta dL}{2}\left(K_2 + \frac{C^2\sigma_{\mathrm{DP}}^2}{B^2}\right)\tau
     +\bigo(\text{Noise}).
\end{equation}

Taking expectations,
\begin{equation}
    \frac{1}{K_1}\,\mathbb{E}\int_0^\tau \|\nabla f(X_t)\|_2^2\,dt
    \le \mathbb{E}[f(X_0) - f(X_\tau)]
     + \frac{\eta dL}{2}\left(K_2 + \frac{C^2\sigma_{\mathrm{DP}}^2}{B^2}\right)\tau.
\end{equation}

Let $\tilde t\sim\mathrm{Unif}(0,\tau)$. Then, by the Law of the Unconscious Statistician,
\begin{equation}
    \mathbb{E}\|\nabla f(X_{\tilde t})\|^2
    = \frac{1}{\tau}\,\mathbb{E}\int_0^\tau \|\nabla f(X_t)\|_2^2\,dt
    \le K_1\left(
    \frac{f(X_0)}{\tau}
     + \frac{\eta dL}{2}\left(K_2 + \frac{C^2\sigma_{\mathrm{DP}}^2}{B^2}\right)
    \right).
\end{equation}

Since $\tau=\eta T$, this is exactly the gradient-norm bound as in Theorem~\ref{dp:thm:gradbound_sgd_formal}, with the same constants $K_1,\, K_2$, now rigorously shown to hold under arbitrary mixtures of clipped and unclipped samples at each iteration.

\end{proof}

We now derive the stationary distribution of DP-SGD at convergence: We empirically validate this result in Figure~\ref{dp:fig:statdist}.

\begin{theorem}\label{dp:thm:statdistr_sgd_formal}
    Let $f(x) = \tfrac{1}{2}x^\top H x$ where $H=\diag(\lambda_1, \dots, \lambda_d)$. The stationary distribution at convergence of DP-SGD is
    \begin{equation}
        \left(\E[X_\tau], \Cov(X_\tau)\right) = \left( X_0 e^{-H\tau}, \frac{T\eta}{2\varepsilon^2}\left(\frac{\varepsilon^2\sigma_\gamma^2}{BT} + \frac{C^2 q^2 \log(1/\delta)}{B^2}\right)(1-e^{-2H\tau})H^{-1}\right).
    \end{equation}
    
\end{theorem}

\begin{proof}
    Since $H$ is diagonal, we can isolate each component. Furthermore, since $f(\cdot)$ is quadratic we can rewrite the SDE as:
    \begin{equation}
        dX_{t,i} = -\lambda_i X_{t,i}dt+\sqrt{\eta}\sqrt{\frac{\sigma_\gamma^2}{B}+\frac{C^2\sigma_{DP}^2}{B^2}}dW_{t,i}.
    \end{equation}
    
    We have immediately that
    \begin{equation}
        \E[X_{t,i}] = X_{0,i}e^{-\lambda_i t}.
    \end{equation}
    
    Applying the It\^o Isometry, we obtain:
    \begin{align*}\textstyle
        & \E[(X_{t,i}-\E[X_{t,i}])^2]\\
        &= \eta\E\left[\int_0^t \left(e^{-\lambda_i (t-s)}\sqrt{\frac{\sigma_\gamma^2}{B} + \frac{C^2\sigma_{DP}^2}{B^2}}dW_s\right)^\top\left(e^{-\lambda_i (t-s)}\sqrt{\frac{\sigma_\gamma^2}{B} + \frac{C^2\sigma_{DP}^2}{B^2}}dW_s\right)\right]\\
        &= \eta \left(\frac{\sigma_\gamma^2}{B} + \frac{C^2\sigma_{DP}^2}{B^2}\right) \int_0^t e^{-2\lambda_i(t-s)}ds\\
        &= \frac{\eta}{2\lambda_i}\left(\frac{\sigma_\gamma^2}{B} + \frac{C^2 q^2 T\log(1/\delta)}{B^2\varepsilon^2}\right)(1-e^{-2\lambda_i t})\\
        &= \frac{T\eta}{2\varepsilon^2\lambda_i}\left(\frac{\varepsilon^2\sigma_\gamma^2}{BT} + \frac{C^2 q^2 \log(1/\delta)}{B^2}\right)(1-e^{-2\lambda_i t}).
    \end{align*}
\end{proof}

\subsection{DP-SignSGD}\label{dp:app:dpsignsgd}

This subsection provides the formal derivation of the SDE model for DP-SignSGD (Theorem~\ref{dp:thm:sdesign}), together with the formal loss and gradient-norm bounds used in the main text (Theorems~\ref{dp:thm:lossbound_sign_formal} and~\ref{dp:thm:gradbound_sign_formal}) and the quadratic stationary distribution (Theorem~\ref{dp:thm:statdistr_sign_formal}).

\paragraph{Idealized clipping regimes vs.\ the mixed regime.} As in the main text (Section~\ref{dp:sec:dpsignsgd}), we first analyze two idealized regimes: (i) \emph{fully-clipped regime} (``Phase~1''), where sampled per-example gradients are clipped and the sign update acts on a privatized, normalized direction; and (ii) \emph{unclipped regime} (``Phase~2''), where clipping is inactive and the privatized gradient is approximately Gaussian after averaging. These regimes are used only to isolate how $\varepsilon$ enters the drift and diffusion. The realistic \emph{mixed} regime (a mixture of clipped and unclipped samples within each mini-batch) is treated in the mixed-phase analysis below (Theorem~\ref{dp:thm:mixed_phase_L_smooth_sign}).

\begin{theorem}\label{dp:thm:sdesign}
    Let $0<\eta<1$, $\tau>0$ and set $T=\floor{\tau/\eta}$ and $K(\nu) = \sqrt{\frac{2}{\nu}}\frac{\Gamma\left(\frac{\nu+1}{2}\right)}{\Gamma\left(\frac{\nu}{2}\right)}$, $\nu\ge 1$. Let $x_k\in\R^d$ denote a sequence of DP-SignSGD iterations defined in Eq.~\ref{dp:eq:dpSignSGD}. Under Assumption~\ref{dp:ass:Noise}, let $X_t$ be the solution of the following SDEs with initial condition $X_0=x_0$:

$\bullet$ Phase~1:
    \begin{equation}\label{dp:eq:sdesignph1}
        d X_t = -  \E_{\gamma}\left[\erf\left(\frac{B}{\sigma_{DP}\sqrt{2}}u_{\gamma}(X_t)\right)\right] dt + \sqrt{\eta} \sqrt{\Bar{\Sigma}(X_t)} d W_t,
    \end{equation}
    where, for a mini-batch $\gamma$ of size $B$, we define the averaged normalized direction
    \begin{equation}\label{dp:eq:def_u_gamma_sign}
        u_{\gamma}(x)\coloneqq \frac{1}{B}\sum_{\xi\in\gamma}\frac{\nabla f_{\xi}(x)}{\norm{\nabla f_{\xi}(x)}_2},
    \end{equation}
    and we keep the diffusion covariance implicit as
    \begin{equation}\label{dp:eq:def_sigma_sign_ph1}
        \Bar{\Sigma}(x)\coloneqq \Cov_{\gamma,DP}\!\left(\sign\left(Cu_{\gamma}(x)+Z_{DP}\right)\right),
        \qquad Z_{DP}\sim\mathcal{N}\!\left(0,\frac{C^2\sigma_{DP}^2}{B^2}I_d\right).
    \end{equation}

$\bullet$ Phase~2:
    \begin{equation}\label{dp:eq:sdesignph2}
        d X_t = -  \erf\left(\frac{\nabla f(X_t)}{\sqrt{2\left(\frac{C^2\sigma_{DP}^2}{B^2}+\frac{\sigma_\gamma^2}{B}\right)}}\right) dt + \sqrt{\eta} \sqrt{\Bar{\Sigma}(X_t)} d W_t,
    \end{equation}    
    where $\Bar{\Sigma}(x) = I_d - \erf\left(\frac{\nabla f(x)}{\sqrt{2\left(\frac{C^2\sigma_{DP}^2}{B^2}+\frac{\sigma_\gamma^2}{B}\right)}}\right)^2$ and $\erf(\cdot)$ is applied component-wise.

    Then, Eq.~\ref{dp:eq:sdesignph1} and Eq.~\ref{dp:eq:sdesignph2} are an order $1$ approximation of the discrete update of Phase~1 and Phase~2 of DP-SignSGD, respectively.
\end{theorem}

\begin{proof}
The proof is virtually identical to that of Theorem~\ref{dp:thm:sdesgd}. Hence, we highlight only the necessary details for each phase. Let $\Bar{\Delta} = x_1 - x$ be the one-step increment.

$\bullet$ Phase~1: In the fully-clipped regime, the privatized direction used by DP-SignSGD is
\begin{equation}
    g(x)=\frac{C}{B}\sum_{\xi\in\gamma}\frac{\nabla f_{\xi}(x)}{\norm{\nabla f_{\xi}(x)}_2}+Z_{DP}
    = C\,u_{\gamma}(x)+Z_{DP},
\end{equation}
with $u_{\gamma}$ as in Eq.~\ref{dp:eq:def_u_gamma_sign} and $Z_{DP}\sim\mathcal{N}\!\left(0,\frac{C^2\sigma_{DP}^2}{B^2}I_d\right)$. Therefore
\begin{equation}
   \E[\Bar{\Delta}] =  -\eta \E_{\gamma,DP} \left[\sign\left(Cu_{\gamma}(x) + Z_{DP}\right)\right].
\end{equation}

Remember that, for any scalar random variable $Y$, we have $\E[\sign(Y)] = 1-2\Prob(Y<0)$, and for $Y\sim\mathcal{N}(0,1)$ it holds $\Phi(y) = \frac{1}{2}\left(1+\erf\left(\frac{y}{\sqrt{2}}\right)\right)$. Fix $i\in\{1,\dots,d\}$. Conditioned on $\gamma$, the random variable $Cu_{\gamma,i}(x)+Z_{DP,i}$ is Gaussian with mean $Cu_{\gamma,i}(x)$ and variance $C^2\sigma_{DP}^2/B^2$, hence
\begin{align}
    \E_{DP}\!\left[\sign\left(Cu_{\gamma,i}(x)+Z_{DP,i}\right)\,\middle|\,\gamma\right]
    &= 1-2\Phi\left(-\frac{B}{\sigma_{DP}}u_{\gamma,i}(x)\right)\nonumber\\
    &= \erf\left(\frac{B}{\sigma_{DP}\sqrt{2}}u_{\gamma,i}(x)\right).
\end{align}
Collecting the coordinates and taking expectation over $\gamma$ yields
\begin{equation}
    \E[\Bar{\Delta}] = -\eta \E_{\gamma}\left[\erf\left(\frac{B}{\sigma_{DP}\sqrt{2}}u_{\gamma}(x)\right)\right].
\end{equation}

For the second moment, define $S(x)\coloneqq \sign(Cu_{\gamma}(x)+Z_{DP})$ and $m(x)\coloneqq \E[S(x)]$. Then
\begin{equation}
    \Cov(\Bar{\Delta})=\eta^2 \Cov(S(x)) \eqqcolon \eta^2 \Bar{\Sigma}(x).
\end{equation}

We emphasize that we do \emph{not} assume the coordinates of $S(x)$ to be independent after averaging over $\gamma$ (off-diagonal entries of $\Bar{\Sigma}(x)$ may be non-zero). Nonetheless, since $S_i(x)\in\{\pm 1\}$, we have for each coordinate
\begin{equation}
    \Var(S_i(x)) = 1-m_i(x)^2,
\end{equation}

and therefore the trace satisfies
\begin{equation}\label{dp:eq:trace_sigma_sign_ph1}
    \Tr(\Bar{\Sigma}(x))=\sum_{i=1}^d \Var(S_i(x)) = d-\|m(x)\|_2^2 \le d.
\end{equation}

This trace bound is the only property of the diffusion used later in Lyapunov arguments. Define now
\begin{align}
    b(x) &\coloneqq -\E_{\gamma}\left[\erf\left(\frac{B}{\sigma_{DP}\sqrt{2}}u_{\gamma}(x)\right)\right],\\
    \Bar{\Sigma}(x) &\coloneqq \Cov_{\gamma,DP}\!\left(\sign\left(Cu_{\gamma}(x)+Z_{DP}\right)\right).
\end{align}

Then, from Lemma~\ref{app:lem:small_noise_sde_moments} and Theorem~\ref{app:thm:milstein_moment_matching} the claim for Phase~1 follows.

$\bullet$ Phase~2: Remember that, from Assumption~\ref{dp:ass:Noise}, $\nabla f_\gamma = \nabla f + Z_\gamma$, where $Z_\gamma\sim\mathcal{N}\left(0,\frac{\sigma_\gamma^2}{B}\right)$. We calculate the expected increment
    \begin{align}
        \E[\Bar{\Delta}] &= -\eta \E\left[\sign(\nabla f_\gamma(x) + Z_{DP})\right]\\
        &= -\eta\E[\sign(\nabla f(x)+Z_\gamma + Z_{DP})]\\
        &= -\eta\erf\left(\frac{\nabla f(x)}{\sqrt{2\left(\frac{C^2\sigma_{DP}^2}{B^2}+\frac{\sigma_\gamma^2}{B}\right)}}\right).
    \end{align} 
    Instead, the covariance becomes
    \begin{align}
        \Cov(\Bar{\Delta})_{ij} =& \eta^2\E_{\gamma, DP}\left[\left(\sign(\nabla f_\gamma + Z_{DP})-\erf\left(\frac{\nabla f(x)}{\sqrt{2\left(\frac{C^2\sigma_{DP}^2}{B^2}+\frac{\sigma_\gamma^2}{B}\right)}}\right)\right)_i\right.\\
        &\left.\left(\sign(\nabla f_\gamma + Z_{DP})-\erf\left(\frac{\nabla f(x)}{\sqrt{2\left(\frac{C^2\sigma_{DP}^2}{B^2}+\frac{\sigma_\gamma^2}{B}\right)}}\right)\right)_j\right]\\
        =&\eta^2\E_{\gamma, DP}\left[\sign(\nabla f_\gamma + Z_{DP})_i\sign(\nabla f_\gamma + Z_{DP})_j\right]\\
        &-\eta^2\erf\left(\frac{\partial_i f(x)}{\sqrt{2\left(\frac{C^2\sigma_{DP}^2}{B^2}+\frac{\sigma_\gamma^2}{B}\right)}}\right)\erf\left(\frac{\partial_j f(x)}{\sqrt{2\left(\frac{C^2\sigma_{DP}^2}{B^2}+\frac{\sigma_\gamma^2}{B}\right)}}\right).
    \end{align}

    If $i=j$, we have
    \begin{equation}
        \Cov(\Bar{\Delta})_{ii} = \eta^2\left(1 - \erf\left(\frac{\partial_i f(x)}{\sqrt{2\left(\frac{C^2\sigma_{DP}^2}{B^2}+\frac{\sigma_\gamma^2}{B}\right)}}\right)^2\right);
    \end{equation}
    
    while if $i\ne j$
    \begin{align}
        \Cov(\Bar{\Delta})_{ij} =& \eta^2\erf\left(\frac{\partial_i f(x)}{\sqrt{2\left(\frac{C^2\sigma_{DP}^2}{B^2}+\frac{\sigma_\gamma^2}{B}\right)}}\right)\erf\left(\frac{\partial_j f(x)}{\sqrt{2\left(\frac{C^2\sigma_{DP}^2}{B^2}+\frac{\sigma_\gamma^2}{B}\right)}}\right)\\
        &-\eta^2\erf\left(\frac{\partial_i f(x)}{\sqrt{2\left(\frac{C^2\sigma_{DP}^2}{B^2}+\frac{\sigma_\gamma^2}{B}\right)}}\right)\erf\left(\frac{\partial_j f(x)}{\sqrt{2\left(\frac{C^2\sigma_{DP}^2}{B^2}+\frac{\sigma_\gamma^2}{B}\right)}}\right) = 0,
    \end{align}
    
    Define now
    \begin{align}
        b(x) &= -\erf\left(\frac{\nabla f(x)}{\sqrt{2\left(\frac{C^2\sigma_{DP}^2}{B^2}+\frac{\sigma_\gamma^2}{B}\right)}}\right)\\
        \Bar{\Sigma}(x) &= I_d - \erf\left(\frac{\nabla f(x)}{\sqrt{2\left(\frac{C^2\sigma_{DP}^2}{B^2}+\frac{\sigma_\gamma^2}{B}\right)}}\right)^2.
    \end{align}
    
    Then, from Lemma~\ref{app:lem:small_noise_sde_moments} and Theorem~\ref{app:thm:milstein_moment_matching} the claim follows.
    
\end{proof}

\begin{corollary}\label{dp:cor:actual_sdes}
Under our assumptions, using the linear approximation $\erf(z)\sim \frac{2}{\sqrt{\pi}}z$ in a neighborhood of $0$ together with Lemma~\ref{dp:cor:gradapprox}, the drift terms in Eq.~\ref{dp:eq:sdesignph1} and Eq.~\ref{dp:eq:sdesignph2} simplify as follows. We keep the diffusion covariance \emph{implicit} (since our Lyapunov bounds depend on it only through its trace).

$\bullet$ Phase~1:
\begin{equation}\label{dp:eq:actual_sdesignph1}
    d X_t
    = -  \sqrt{\frac{2}{ d \pi}} \frac{B K(\nu)}{\sigma_{DP} \sigma_{\gamma}} \nabla f(X_t)\, dt
    + \sqrt{\eta}\, \Bar{\Sigma}_1(X_t)^{1/2}\, d W_t,
\end{equation}

where $\Bar{\Sigma}_1(x)=\Cov_{\gamma,DP}\!\left(\sign\left(Cu_{\gamma}(x)+Z_{DP}\right)\right)$ with $u_\gamma$ as in Eq.~\ref{dp:eq:def_u_gamma_sign} and $Z_{DP}$ as in Eq.~\ref{dp:eq:def_sigma_sign_ph1}.

$\bullet$ Phase~2:
\begin{equation}\label{dp:eq:actual_sdesignph2}
    dX_t
    = -\sqrt{\frac{2}{\pi}}\frac{1}{\sqrt{\frac{C^2\sigma_{DP}^2}{B^2}+\frac{\sigma_\gamma^2}{B}}}\nabla f(X_t)\, dt
    + \sqrt{\eta}\,\Bar{\Sigma}_2(X_t)^{1/2}\, dW_t,
\end{equation}

where $\Bar{\Sigma}_2(x)\coloneqq I_d - \erf\left(\frac{\nabla f(x)}{\sqrt{2\left(\frac{C^2\sigma_{DP}^2}{B^2}+\frac{\sigma_\gamma^2}{B}\right)}}\right)^2$.

Moreover, the diffusion satisfies
\begin{equation}\label{dp:eq:trace_sigma_sign}
    \Tr(\Bar{\Sigma}_j(x)) \le d,
\end{equation}

which is the only property of the diffusion used in our trace-based Lyapunov bounds.
\end{corollary}

\begin{proof}
Let us recall that
\begin{equation}
    u_{\gamma}(x)\coloneqq \frac{1}{B}\sum_{\xi\in\gamma}\frac{\nabla f_{\xi}(x)}{\norm{\nabla f_{\xi}(x)}_2}.
\end{equation}

Then, $\abs{u_{\gamma,i}(x)}\ll 1$ for all $i=1,\dots,d$ by definition. Additionally, let us consider the term $\frac{\abs{\partial_i f(x)}}{\sqrt{2\left(\frac{C^2\sigma_{DP}^2}{B^2}+\sigma_\gamma^2/B\right)}}$, which appears in Eq.~\ref{dp:eq:sdesignph2} in the argument of the error function $\erf$. That can be interpreted as a Signal-to-Noise Ratio (SNR), and it is clear that if this is large, the descent is stronger, while if it is small, the descent is weaker. To derive our results, we put ourselves in the worst-case-scenario where the SNR is small, e.g., $\frac{\abs{\partial_i f(x)}}{\sqrt{2\left(\frac{C^2\sigma_{DP}^2}{B^2}+\sigma_\gamma^2/B\right)}}\ll 1$. We add that this is particularly true when $\varepsilon \rightarrow 0$, which is the high-privacy regime we study in this chapter.

$\bullet$ Phase~1: Since $\abs{u_{\gamma,i}(x)}\ll 1$, we can use $\erf(z)\sim \frac{2}{\sqrt{\pi}}z$ and write
\begin{align}
    \E_{\gamma}\left[\erf\left(\frac{B}{\sigma_{DP}\sqrt{2}}u_{\gamma}(x)\right)\right]
    &=  \E_{\gamma}\left[\sqrt{\frac{2}{\pi}}\frac{B}{\sigma_{DP}}u_{\gamma}(x)\right]\nonumber\\
    &= \sqrt{\frac{2}{\pi}}\frac{B}{\sigma_{DP}}\,\E_{\xi}\left[\frac{\nabla f_{\xi}(x)}{\norm{\nabla f_{\xi}(x)}_2}\right]\nonumber\\
    &= \sqrt{\frac{2}{d\pi}}\frac{B K(\nu)}{\sigma_{DP}\sigma_{\gamma}}\nabla f(x),
\end{align}

where in the last step we used Lemma~\ref{dp:cor:gradapprox}. Therefore, the drift in Eq.~\ref{dp:eq:sdesignph1} becomes the one stated in Eq.~\ref{dp:eq:actual_sdesignph1}.

For the diffusion term we keep $\Bar{\Sigma}_1(x)=\Cov_{\gamma,DP}(S_1(x))$ implicit, where $S_1(x)\coloneqq \sign(Cu_\gamma(x)+Z_{DP})$ and $m_1(x)\coloneqq \E[S_1(x)]$. Since $S_{1,i}(x)\in\{\pm 1\}$, we have $\Var(S_{1,i}(x))=1-m_{1,i}(x)^2$, hence $\Tr(\Bar{\Sigma}_1(x))=d-\|m_1(x)\|_2^2\le d$.

$\bullet$ Phase~2: Since $\abs{\frac{\partial_i f(x)}{\sqrt{2\left(\frac{C^2\sigma_{DP}^2}{B^2}+\sigma_\gamma^2/B\right)}}}\ll 1$ for $i=1,\dots,d$, we can use the same linear approximation of the error function. In detail, one has
\begin{align}
    \erf\left(\frac{\nabla f(x)}{\sqrt{2\left(\frac{C^2\sigma_{DP}^2}{B^2}+\frac{\sigma_\gamma^2}{B}\right)}}\right)
    = \frac{2}{\sqrt{\pi}}\frac{\nabla f(x)}{\sqrt{2\left(\frac{C^2\sigma_{DP}^2}{B^2}+\frac{\sigma_\gamma^2}{B}\right)}}
    =  \sqrt{\frac{2}{\pi}}\frac{1}{\sqrt{\frac{C^2\sigma_{DP}^2}{B^2}+\frac{\sigma_\gamma^2}{B}}}\nabla f(x).
\end{align}
Therefore, Eq.~\ref{dp:eq:sdesignph2} becomes Eq.~\ref{dp:eq:actual_sdesignph2}. The diffusion covariance $\Bar{\Sigma}_2(x)=I_d - S_2$ with $S_2(x)\coloneqq \erf\left(\frac{\nabla f(x)}{\sqrt{2\left(\frac{C^2\sigma_{DP}^2}{B^2}+\frac{\sigma_\gamma^2}{B}\right)}}\right)^2$ also satisfies $\Tr(\Bar{\Sigma}_2(x))=d-\norm{S_2(x)}_2^2\le d$ by the same argument.
\end{proof}

\begin{remark}\label{dp:rem:trace_only_sign}
In the loss and gradient-norm bounds that follow, the diffusion enters only through the trace term $\Tr(\nabla^2 f(X_t)\Bar{\Sigma}(X_t))\le L\,\Tr(\Bar{\Sigma}(X_t))$. Since $\Bar{\Sigma}(x)=\Cov(S(x))$ for some $S(x)\in\{\pm 1\}^d$, we always have $\Tr(\Bar{\Sigma}(x))\le d$; hence we keep $\Bar{\Sigma}$ implicit and do not require any diagonal approximation or coordinate-independence assumption.
\end{remark}

\begin{theorem}\label{dp:thm:lossbound_sign_formal}
    Let $f$ be $L$-smooth and $\mu$-PL. Then, for $t\in[0,\tau]$, we have that
    
$\bullet$ Phase~1, i.e., when the gradient is clipped, the loss satisfies:
        \begin{equation} 
        \E[f(X_t)] \lesssim f(X_0) e^{\frac{-\mu B }{\sigma_\gamma  \sqrt{d T} } \frac{\varepsilon}{\Phi } t}+ \left( 1 - e^{\frac{-\mu B}{\sigma_\gamma  \sqrt{d T} } \frac{\varepsilon}{\Phi } t}\right) \frac{\sqrt{T}\eta L d^{\frac{3}{2}}\sigma_\gamma}{\mu B} \frac{\Phi}{ \varepsilon};
        \end{equation}
    
$\bullet$ Phase~2, i.e., when the gradient is \textit{not} clipped, the loss satisfies:
        \begin{equation} 
        \E[f(X_t)] \lesssim f(X_0) e^{\frac{-\mu\varepsilon t}{\sqrt{\varepsilon^2\frac{\sigma_\gamma^2}{B} +  \frac{C^2\Phi^2}{B^2} T}} }+ \left( 1 - e^{ \frac{-\mu\varepsilon t}{\sqrt{\varepsilon^2\frac{\sigma_\gamma^2}{B} +  \tfrac{ C^2\Phi^2}{B^2} T}} }\right) \frac{\sqrt{T}\eta L d }{\mu}\sqrt{\tfrac{\varepsilon^2\sigma_\gamma^2}{BT} +  \tfrac{C^2\Phi^2}{B^2}} \frac{1}{\varepsilon}.
        \end{equation}

\end{theorem}
\begin{proof}
    First of all, observe that in both phases $\Bar{\Sigma}(x)=\Cov(S(x))$ for some $S(x)\in\{\pm 1\}^d$. In particular, $\Tr(\Bar{\Sigma}(x))\le d$ (and thus $\Tr(\nabla^2 f(X_t)\Bar{\Sigma}(X_t))\le Ld$ when $\nabla^2 f\preceq LI_d$).
    
$\bullet$ Phase~1: Since $f$ is $\mu$-PL and $L$-smooth it follows that $2\mu f(x)\le \norm{\nabla f(x)}^2$ and $\nabla^2 f(x)\preceq L I_d$. Then, By applying the It\^o formula, we have
    \begin{align}
        df(X_t) &\le -\sqrt{\frac{2}{d\pi T}}\frac{K(\nu)}{\sigma_\gamma}\frac{B\varepsilon}{q\log(1/\delta)}\norm{\nabla f(X_t)}_2^2dt + \frac{\eta}{2}\Tr\left(\nabla^2 f(X_t) \Bar{\Sigma}(X_t)\right)dt + \bigo(\text{Noise})\\
        &\le -2\mu \sqrt{\frac{2}{d\pi T}}\frac{K(\nu)}{\sigma_\gamma}\frac{B\varepsilon}{q\log(1/\delta)} f(X_t)dt + \frac{\eta d L}{2}dt + \bigo(\text{Noise}).
    \end{align}
    
    Therefore,
    \begin{align}
        \E[f(X_t)] \leq & f(X_0) e^{- 2 \mu \left(\sqrt{\frac{2}{d\pi T}}\frac{K(\nu)}{\sigma_\gamma}\frac{B\varepsilon}{q\log(1/\delta)}\right) t}\\
        &+ \left( 1 - e^{- 2 \mu \left(\sqrt{\frac{2}{d\pi T}}\frac{K(\nu)}{\sigma_\gamma}\frac{B\varepsilon}{q\log(1/\delta)}\right) t}\right)\sqrt{\frac{ \pi T}{2}} \frac{\eta d^{\frac{3}{2}}L \sigma_{\gamma}}{4 \mu K(\nu) }\frac{q\log(1/\delta)}{B\varepsilon}.
    \end{align}

$\bullet$ Phase~2: As for Phase~1, by applying the It\^o formula one has
    \begin{align}
        df(X_t) \le& -\sqrt{\frac{2}{\pi}}\frac{1}{\sqrt{\varepsilon^2B^{-1}\sigma_\gamma^2+B^{-2}C^2q^2\log(1/\delta)T}}\varepsilon\norm{\nabla f(X_t)}_2^2dt \\
        & + \frac{\eta}{2}\Tr\left(\nabla^2 f(X_t) \Bar{\Sigma}(X_t)\right)dt + \bigo(\text{Noise})\\
        \le& -2\mu \sqrt{\frac{2}{\pi}}\frac{1}{\sqrt{\varepsilon^2B^{-1}\sigma_\gamma^2+B^{-2}C^2q^2\log(1/\delta)T}}\varepsilon f(X_t)dt + \frac{\eta d L}{2}dt + \bigo(\text{Noise}).
    \end{align}
    
    Therefore
    \begin{align}
        \E[f(X_t)] \le&  f(X_0) e^{- \sqrt{\frac{2}{\pi}}\frac{2\mu}{\sqrt{\varepsilon^2B^{-1}\sigma_\gamma^2+B^{-2}C^2q^2\log(1/\delta)T}}\varepsilon t}\\ 
        &+ \left( 1 - e^{- \sqrt{\frac{2}{\pi}}\frac{2\mu}{\sqrt{\varepsilon^2B^{-1}\sigma_\gamma^2+B^{-2}C^2q^2\log(1/\delta)T}}\varepsilon t}\right) \sqrt{\frac{\pi T}{2}}\frac{\eta dL }{4 \mu} \sqrt{\frac{\varepsilon^2\sigma_\gamma^2}{BT}+\frac{C^2q^2\log(1/\delta)}{B^2}}\frac{1}{\varepsilon} \nonumber.
    \end{align}
    
    Finally, by suppressing problem-independent constants, such as $2,\pi,K(\nu)$, the claim follows.
    
\end{proof}

\begin{theorem}\label{dp:thm:gradbound_sign_formal}
Let $f$ be an $L$-smooth function. Define
    \begin{equation}\label{dp:eq:K-sign}
        K_3 = \max\left\{\sqrt{\frac{ d \pi }{2}} \frac{ \sigma_{\gamma}q\sqrt{\log(1/\delta)}}{BK(\nu)}, \sqrt{\frac{\pi}{2}} \sqrt{\frac{\varepsilon^2\sigma_\gamma^2}{BT}+\frac{C^2q^2\log(1/\delta)}{B^2}}\right\}.
    \end{equation}
Then
    \begin{equation}
    \E \left[ \lVert \nabla f(X_{\Tilde{t}}) \rVert_2^2 \right] \lesssim K_3\left(\frac{f(X_0)}{\eta\sqrt{T}} + \eta d L \sqrt{T} \right) \frac{1}{\varepsilon},
    \end{equation}
    where $\Tilde{t}\sim \mathrm{Unif}(0,\tau)$.
\end{theorem}

\begin{proof}
    Since in both phases $\Bar{\Sigma}(x)=\Cov(S(x))$ for some $S(x)\in\{\pm 1\}^d$, we have $\Tr(\Bar{\Sigma}(x))\le d$, hence $\Tr(\nabla^2 f(X_t)\Bar{\Sigma}(X_t))\le Ld$ when $\nabla^2 f\preceq LI_d$. Therefore, for a worst-case analysis the drift is the only term worth comparing. Let then $K_3$ as in Eq.~\ref{dp:eq:K-sign}. Applying the It\^o formula to the worst-case SDE we have
    \begin{align}
        df(X_t)&\le -\varepsilon(\sqrt{T}K_3)^{-1}\norm{\nabla f(X_t)}_2^2dt + \frac{\eta}{2}\Tr\left(\nabla^2 f(X_t) \Bar{\Sigma}(X_t)\right)dt + \bigo(\text{Noise})\\
        &\le -\varepsilon(\sqrt{T}K_3)^{-1}\norm{\nabla f(X_t)}_2^2dt + \frac{\eta d L}{2}dt + \bigo(\text{Noise}).
    \end{align}
    
    Then, by integrating and taking the expectation
    \begin{align}
        &\E\int_0^\tau\norm{\nabla f(X_t)}_2^2dt\le K_3\sqrt{T}\left(f(X_0)+ \frac{\eta d L \tau}{2}\right)\varepsilon^{-1}\\
        \Longrightarrow & \E\int_0^\tau\frac{1}{\tau}\norm{\nabla f(X_t)}_2^2dt\le \frac{K_3}{\eta\sqrt{T}}\left(f(X_0)+ \frac{\eta d L \tau}{2}\right)\varepsilon^{-1} \\
        \Longrightarrow & \E\left[\norm{\nabla f(X_{\Tilde{t}})}_2^2\right]\le K_3\left(\frac{f(X_0)}{\eta\sqrt{T}}+\frac{\eta d L\sqrt{T}}{2}\right)\frac{1}{\varepsilon}.
    \end{align}
    
    where in the last step we used the Law of the Unconscious Statistician and $\Tilde{t}\sim \mathrm{Unif}(0,\tau)$. Finally, by suppressing problem-independent constants, we get the thesis.
\end{proof}

\subsubsection{ Mixed-Regime Gradient Bound}\label{dp:sec:mixedsign}

Analogously to Section~\ref{dp:sec:mixedsgd}, we extend the idealized fully-clipped/unclipped analysis to the realistic \emph{mixed} regime in which each mini-batch contains both clipped and unclipped samples. The following result shows that the same $\mathcal{O}(1/\varepsilon)$ gradient-norm scaling as in Theorem~\ref{dp:thm:gradbound_sign_formal} continues to hold in this mixed regime (up to constants).

\begin{theorem}\label{dp:thm:mixed_phase_L_smooth_sign}
Let $f:\mathbb{R}^d\to\mathbb{R}$ be $L$-smooth. In the mixed regime, we can write the SDE of DP-SignSGD as
\begin{equation}
dX_t
= b_{\mathrm{mix}}(X_t)\,dt
 + \sqrt{\eta}\,\Bar{\Sigma}_{\mathrm{mix}}(X_t)^{1/2}dW_t,
\end{equation}

where
\begin{align}
    b_{\mathrm{mix}}(x) &= -\E_{\gamma,DP}\left[\erf\left(\frac{B}{C\sigma_{DP}\sqrt{2}}G(x)\right)\right],\\
    \Bar{\Sigma}_{\mathrm{mix}}(x) &\coloneqq \Cov_{\gamma,DP}\left(\sign\left(G(x)+\frac{1}{B}Z_{DP}\right)\right),
\end{align}

with
\begin{equation}
    G(x) = \frac{1}{B}\sum_{\xi\in\gamma} \mathcal{C}[\nabla f_{\xi}(x)],
    \qquad
    Z_{DP}\sim\mathcal{N}(0,C^2\sigma_{DP}^2 I_d).
\end{equation}

In particular, letting $m_{\mathrm{mix}}(x)\coloneqq \E\left[\erf\left(\frac{B}{C\sigma_{DP}\sqrt{2}}G(x)\right)\right]$, we have $\Tr(\Bar{\Sigma}_{\mathrm{mix}}(x)) = d-\|m_{\mathrm{mix}}(x)\|_2^2 \le d$.

Define
\begin{equation}\label{dp:eq:K4}
    K_4 = \max\left\{\sqrt{\frac{\pi d}{2}}\frac{\sigma_\gamma q\sqrt{\log(1/\delta)}}{BK(\nu)},\sqrt{\frac{\pi}{2}}\frac{Cq\sqrt{\log(1/\delta)}}{B}\right\}.
\end{equation}

Then
\begin{equation}
    \E\left[\norm{\nabla f(X_{\Tilde{t}})}_2^2\right]\le K_4\left(\frac{f(X_0)}{\eta\sqrt{T}}+\frac{\eta d L\sqrt{T}}{2}\right)\frac{1}{\varepsilon},
\end{equation}
where $\Tilde{t}\sim \mathrm{Unif}(0,\tau)$.
\end{theorem}

\begin{remark}
By construction we have $K_4 \le K_3$, so Theorem~\ref{dp:thm:mixed_phase_L_smooth_sign} provides a formally tighter upper bound than Theorem~\ref{dp:thm:gradbound_sign_formal}. However, note that the first term in the definitions of $K_3$ and $K_4$ (Equations~\ref{dp:eq:K-sign} and~\ref{dp:eq:K4}, respectively) scales as $\sqrt{d}$. Since $d$ is assumed to be large, this term typically dominates the maximum in both constants. As a consequence, in the high-dimensional regime of interest we effectively have $K_3 = K_4$, and the improvement from the mixed-phase analysis is negligible in practice.
\end{remark}

\begin{proof} 
We divide the proof into two steps: i) SDE derivation, ii) gradient bound.

$\bullet$ Step 1: SDE derivation. Write one update of DP-SignSGD in the mixed regime as
\begin{equation}
    x_{k+1} = x_k - \eta\, S_k,
    \qquad
    S_k \coloneqq \sign\left(G_k+\frac{1}{B}Z_{\mathrm{DP}}\right),
\end{equation}

where
\begin{equation}
    G_k \coloneqq \frac{1}{B}\sum_{\xi\in\gamma_k} \mathcal{C}[\nabla f_\xi(x_k)],
    \qquad
    Z_{\mathrm{DP}}\sim\mathcal{N}(0,C^2\sigma_{DP}^2 I_d).
\end{equation}

Conditioned on $\gamma_k$, each coordinate of $G_k+\frac{1}{B}Z_{\mathrm{DP}}$ is Gaussian with mean $(G_k)_i$ and variance $C^2\sigma_{DP}^2/B^2$, hence
\begin{equation}
    \E_{DP}\!\left[(S_k)_i \,\middle|\, \gamma_k\right]
    = \erf\left(\frac{B}{C\sigma_{DP}\sqrt{2}}(G_k)_i\right).
\end{equation}

Collecting the coordinates and taking expectation over $\gamma_k$ gives
\begin{equation}
    \E[x_{k+1}-x_k]
    = -\eta\, \E\left[\erf\left(\frac{B}{C\sigma_{DP}\sqrt{2}}G_k\right)\right]
    \eqqcolon \eta\, b_{\mathrm{mix}}(x_k).
\end{equation}

For the second moment, define
\begin{equation}
    \Bar{\Sigma}_{\mathrm{mix}}(x)\coloneqq \Cov_{\gamma,DP}(S_k)\quad\text{with }x=x_k.
\end{equation}

Then
\begin{equation}
    \Cov(x_{k+1}-x_k) = \eta^2 \Bar{\Sigma}_{\mathrm{mix}}(x_k).
\end{equation}

Since $S_k\in\{\pm 1\}^d$, we have $\Tr(\Bar{\Sigma}_{\mathrm{mix}}(x))\le d$. Therefore, by Lemma~\ref{app:lem:small_noise_sde_moments} and Theorem~\ref{app:thm:milstein_moment_matching} we obtain the SDE
\begin{equation}
    dX_t = b_{\mathrm{mix}}(X_t)\,dt + \sqrt{\eta}\,\Bar{\Sigma}_{\mathrm{mix}}(X_t)^{1/2}dW_t.
\end{equation}

$\bullet$ Step 2: Gradient bound. As argued in the proof of Corollary~\ref{dp:cor:actual_sdes}, $\abs{\frac{B}{C\sigma_{DP}\sqrt{2}}G(x)}\ll 1$ (componentwise) without loss of generality. Using $\erf(z)\sim \frac{2}{\sqrt{\pi}}z$ in a neighborhood of $0$, we obtain the linearized drift
\begin{equation}
    b_{\mathrm{mix}}(x)
    \approx -\sqrt{\frac{2}{\pi}}\frac{B}{C\sigma_{DP}}\,\E[G(x)].
\end{equation}

In the mixed regime, we can write (for some $p_k\in[0,1]$ encoding the expected clipping rate at $x_k$)
\begin{equation}
    \E[G(x)]
    = p_k\, C\,\E_{\xi}\left[\frac{\nabla f_{\xi}(x)}{\|\nabla f_{\xi}(x)\|_2}\right]
    + (1-p_k)\,\E_{\xi}\!\left[\nabla f_{\xi}(x)\right].
\end{equation}

Using Lemma~\ref{dp:cor:gradapprox} for the clipped component and unbiasedness for the unclipped component yields
\begin{equation}
    \nabla f(x)^\top \E[G(x)]
    = \left(p_k\frac{C K(\nu)}{\sigma_\gamma\sqrt{d}}+(1-p_k)\right)\|\nabla f(x)\|_2^2.
\end{equation}

Therefore, applying the It\^o formula and using $\Tr(\nabla^2 f(X_t)\Bar{\Sigma}_{\mathrm{mix}}(X_t))\le L\,\Tr(\Bar{\Sigma}_{\mathrm{mix}}(X_t))\le Ld$, we have
\begin{align}
    df(X_t)
    &\le -\sqrt{\frac{2}{\pi}}\frac{B}{C\sigma_{DP}}\nabla f(X_t)^\top \E[G(X_t)]\, dt
      + \frac{\eta}{2}\Tr\left(\nabla^2f(X_t)\Bar{\Sigma}_{\mathrm{mix}}(X_t)\right)dt + \bigo(\text{Noise})\nonumber\\
    &\le -(p_k a_1 + (1-p_k)a_2)\,\|\nabla f(X_t)\|_2^2\, dt
      + \frac{\eta d L}{2}dt + \bigo(\text{Noise}),
\end{align}

where $a_1 = \sqrt{\frac{2}{\pi}}\frac{B}{\sigma_{DP}}\frac{K(\nu)}{\sigma_\gamma\sqrt{d}}$ and $a_2=\sqrt{\frac{2}{\pi}}\frac{B}{C\sigma_{DP}}$.

Expanding $\sigma_{DP}$ and defining $K_4$ as in Eq.~\ref{dp:eq:K4}, we have
\begin{equation}
    \varepsilon\sqrt{T^{-1}}K_4^{-1}\le p_k a_1 + (1-p_k)a_2,\qquad \forall p_k\in[0,1].
\end{equation}

Thus
\begin{equation}
    df(X_t) \le -\varepsilon\sqrt{T^{-1}}K_4^{-1}\|\nabla f(X_t)\|_2^2\,dt + \frac{\eta dL }{2}dt + \bigo(\text{Noise}).
\end{equation}

Taking expectations and integrating over $[0,\tau]$ gives
\begin{align}
    &\E\int_0^\tau \|\nabla f(X_t)\|_2^2 \, dt \le \varepsilon^{-1}\sqrt{T}\,K_4\left(f(X_0)+\frac{\eta d L \tau}{2}\right)\\
    \Longrightarrow \;& \E\int_0^\tau\frac{1}{\tau}\|\nabla f(X_t)\|_2^2dt\le \frac{K_4}{\eta\sqrt{T}}\left(f(X_0)+ \frac{\eta d L \tau}{2}\right)\varepsilon^{-1} \\
    \Longrightarrow \;& \E\left[\|\nabla f(X_{\Tilde{t}})\|_2^2\right]\le K_4\left(\frac{f(X_0)}{\eta\sqrt{T}}+\frac{\eta d L\sqrt{T}}{2}\right)\frac{1}{\varepsilon},
\end{align}

where in the last step we used the Law of the Unconscious Statistician and $\Tilde{t}\sim \mathrm{Unif}(0,\tau)$.

\end{proof}

Finally, we derive the stationary distribution of DP-SignSGD: We empirically validate it in Figure~\ref{dp:fig:statdist}.

\begin{theorem}\label{dp:thm:statdistr_sign_formal}
    Let $f(x) = \tfrac{1}{2}x^\top H x$ where $H = \diag(\lambda_1, \dots, \lambda_d)$. The stationary distribution of Phase~2 is
    \begin{align}
        \E\left[X_T\right] =& X_0e^{- K H \tau};\\
        \Cov(X_T) =& X_0^2e^{-2KH\tau}\left(e^{-\eta K^2H\tau}-1\right) \\
        &+ \eta\left(2KH+\eta H^2 K^2\right)^{-1}\left(1-e^{-(2KH+\eta K^2H^2)\tau}\right)
    \end{align}
    
    where $K = \sqrt{\frac{2}{\pi}}\frac{1}{\sqrt{\varepsilon^2B^{-1}\sigma_\gamma^2+B^{-2}C^2q^2\log(1/\delta)T}}\varepsilon$.
\end{theorem}

\begin{proof}
    Since $H$ is diagonal, we can work component-wise. Let us remember the SDE:
    \begin{equation}
        dX_{t,i} = - \sqrt{\frac{2}{ \pi}}\frac{1}{\sqrt{\frac{C^2\sigma_{DP}^2}{B^2}+\frac{\sigma_\gamma^2}{B}}} \lambda_i X_{t,i}dt + \sqrt{\eta}\sqrt{1-\frac{2}{\pi\left(\frac{C^2\sigma_{DP}^2}{B^2}+\frac{\sigma_\gamma^2}{B}\right)}\lambda_i^2 X_{t,i}^2}dW_t.
    \end{equation}
    
    To ease the notation, we write $K = \sqrt{\frac{2}{\pi}}\frac{1}{\sqrt{\varepsilon^2B^{-1}\sigma_\gamma^2+B^{-2}C^2q^2\log(1/\delta)T}}\varepsilon$. Hence, we can write $X_{t,i}$ in closed form as
    \begin{equation}
        X_{t,i} = x_{0,i}e^{-K\lambda_i t} + \sqrt{\eta}\int_0^t e^{-K\lambda_i (t-s)}\sqrt{1-K^2 \lambda_i^2 X_{t,i}^2} dW_s.
    \end{equation}

    Due to the properties of the stochastic integral, we immediately have
    \begin{equation}
        \E\left[X_{t,i}\right] = X_{0,i}e^{- \sqrt{\frac{2}{\pi}}\frac{1}{\sqrt{\varepsilon^2B^{-1}\sigma_\gamma^2+B^{-2}C^2q^2\log(1/\delta)T}}\varepsilon\lambda_i t}.
    \end{equation}

    Using the It\^o formula on $g(x) = x^2$, we have
    \begin{align}
        & d\left(X_{t,i}^2\right) = - 2 K\lambda_i X_{t,i}^2 dt + \frac{\eta}{2}2 dt - \frac{\eta}{2}2 K^2 \lambda_i^2X_{t,i}^2 dt + \bigo(\text{Noise})\\
        \Longrightarrow & \E[X_{t,i}^2] = X_{0,i}^2 e^{-(2K\lambda_i+\eta K^2\lambda_i^2)t} + \frac{\eta}{2K\lambda_i+\eta \lambda_i^2 K^2}\left(1-e^{-(2K\lambda_i+\eta K^2\lambda_i^2)t}\right),
    \end{align}

    therefore
    \begin{align}
        \Cov(X_{t,i}) &= \E[X_{t,i}^2]-\E[X_{t,i}]^2\\
        &= X_{0,i}^2 e^{-(2K\lambda_i+\eta K^2\lambda_i^2)t} + \frac{\eta}{2K\lambda_i+\eta \lambda_i^2 K^2}\left(1-e^{-(2K\lambda_i+\eta K^2\lambda_i^2)t}\right) - X_{0,i}^2e^{-2K\lambda_i t} \nonumber\\
        &= X_{0,i}^2e^{-2K\lambda_it}\left(e^{-\eta K^2\lambda_i^2t}-1\right) + \frac{\eta}{2K\lambda_i+\eta \lambda_i^2 K^2}\left(1-e^{-(2K\lambda_i+\eta K^2\lambda_i^2)t}\right).
    \end{align}

\end{proof}

Finally, we present a result that allows us to determine which of DP-SignSGD and DP-SGD is more advantageous depending on the training setting.

\begin{corollary}\label{dp:cor:sign-vs-sgd}
If $\tfrac{\sigma_\gamma^2}{B} \ge 1$, then DP-SignSGD always achieves a better privacy-utility trade-off than DP-SGD, though its convergence is slower. If $\tfrac{\sigma_\gamma^2}{B} < 1$, there exists a critical privacy level
\begin{equation}
    \varepsilon^\star
    = \sqrt{\frac{C^2 T B}{n^2\left(B-\sigma_\gamma^2\right)} \log\left(\tfrac{1}{\delta}\right)},
\end{equation}

such that DP-SignSGD outperforms DP-SGD in utility whenever $\varepsilon < \varepsilon^\star$, but still converges more slowly than DP-SGD.
\end{corollary}

\begin{proof}
The Phase~2 asymptotic terms at $t=T$ are
\begin{equation}
    A_{\text{SGD}}=\frac{T\eta dL}{\mu}\left(\tfrac{\varepsilon^2\sigma_\gamma^2}{TB}+C^2\tfrac{\Phi^2}{B^2}\right)\tfrac{1}{\varepsilon^2},\qquad A_{\text{Sign}}=\frac{\sqrt{T}\eta dL}{\mu}\sqrt{\tfrac{\varepsilon^2\sigma_\gamma^2}{TB}+C^2\tfrac{\Phi^2}{B^2}}\;\tfrac{1}{\varepsilon}.
\end{equation}

We compare $A_{\text{Sign}}<A_{\text{SGD}}$. Cancelling the common factor $\tfrac{\eta dL}{\mu}$ gives
\begin{equation}
    \frac{\sqrt{T}}{\varepsilon}\sqrt{\tfrac{\varepsilon^2\sigma_\gamma^2}{TB}+C^2\tfrac{\Phi^2}{B^2}}
    <\frac{T}{\varepsilon^2}\left(\tfrac{\varepsilon^2\sigma_\gamma^2}{TB}+C^2\tfrac{\Phi^2}{B^2}\right).
\end{equation}

Multiplying by $\varepsilon^2$ and dividing by the positive square root yields
\begin{equation}
    \varepsilon\sqrt{T}<T\sqrt{\tfrac{\varepsilon^2\sigma_\gamma^2}{TB}+C^2\tfrac{\Phi^2}{B^2}}.
\end{equation}

All quantities are non-negative, so squaring preserves the inequality:
\begin{equation}
    \varepsilon^2 T<T^2\left(\tfrac{\varepsilon^2\sigma_\gamma^2}{TB}+C^2\tfrac{\Phi^2}{B^2}\right)
    \;\Longleftrightarrow\;
    \left(1-\tfrac{\sigma_\gamma^2}{B}\right)\varepsilon^2
    <C^2\tfrac{\Phi^2}{B^2}T.
\end{equation}

Using $\tfrac{\Phi}{B}=\tfrac{1}{n}\sqrt{\log(1/\delta)}$ gives
\begin{equation}
    \left(1-\tfrac{\sigma_\gamma^2}{B}\right)\varepsilon^2
    <\frac{C^2}{n^2}T\log\left(\tfrac{1}{\delta}\right).
\end{equation}

If $\tfrac{\sigma_\gamma^2}{B}\ge 1$, the left coefficient is non-positive and the inequality holds for all $\varepsilon>0$. If $\tfrac{\sigma_\gamma^2}{B}<1$, solving for $\varepsilon$ yields
\begin{equation}
    \varepsilon
    <\sqrt{\frac{C^2 T B}{n^2\left(B-\sigma_\gamma^2\right)} \log\left(\tfrac{1}{\delta}\right)}
    =\varepsilon^\star,
\end{equation}

which proves the claim.
\end{proof}

Interestingly, by keeping $\eta$ and $C$ depend on the optimizer, we get

\begin{equation}
    \sqrt{T}\eta_{\mathrm{sign}}\sqrt{\frac{\sigma_\gamma^2}{BT} + \frac{C_{\mathrm{sign}}^2 \Phi^2}{B^2 \varepsilon^2}}
    \;<\;
    T \eta_{\mathrm{sgd}}\left(\frac{\sigma_\gamma^2}{BT} + \frac{C_{\mathrm{sgd}}^2 \Phi^2}{B^2 \varepsilon^2}\right).
\end{equation}
We observe that if $\sigma_\gamma \rightarrow \infty$, DP-SignSGD is always better than DP-SGD, while if $\sigma_\gamma \rightarrow 0$, there is always a threshold $\varepsilon^\star$. Since the algebraic expressions are complex, we believe this is enough to show that our insight is much more general than the case derived here and presented in the main text.

\section{Experimental Details and Additional Results}\label{dp:sec:Aexperiments}

Our empirical analysis is based on the official GitHub repository \url{https://github.com/kenziyuliu/DP2} released with the Google paper~\citep{li2023stp}. In particular we consider the two following classification problems:

\textbf{IMDB} \citep{maas2011imdb} is a sentiment analysis dataset for movie reviews, posed as a binary classification task. It contains 25,000 training samples and 25,000 test samples, with each review represented using a vocabulary of 10,000 words. We train a logistic regression model with 10,001 parameters.

\textbf{StackOverflow} \citep{kaggle2022stackoverflow}, \citep{tff2022stackoverflow} is a large-scale text dataset derived from Stack Overflow questions and answers. Following the setup in~\citep{tff2022stackoverflow}, we consider the task of predicting the tag(s) associated with a given sentence, but we restrict our experiments to the standard centralized training setting rather than the federated one. We randomly select 246,092 sentences for training and 61,719 for testing, each represented with 10,000 features. The task is cast as a 500-class classification problem, yielding a model with approximately 5 million parameters.

\textbf{MovieLens-100k} \citep{harper2015movielens} is a widely used movie-rating dataset for recommendation systems. It consists of 100,000 ratings provided by 943 users across 1,682 movies ($\approx$6\% non-zero entries). We consider a non-convex matrix factorization problem with an embedding dimension of 100, resulting in 262,500 parameters. Each observed rating is treated as an individual “record” for differential privacy, and the non-zero entries are randomly split into training and evaluation sets.

\paragraph{Optimizers.} We train both classification problems using DP-SGD, DP-SignSGD and DP-Adam. For $k\ge 0$, learning rate  $\eta$, variance $\sigma_{\text{DP}}^2$, and batches $\gamma_k$ of size $B$ modeled as i.i.d. uniform random variables taking values in $\{1,\dots,n\}$. Let $g_k$ be the private gradient, defined as
\begin{equation}\label{dp:eq:privategrad_App}
    g_k \coloneqq \frac{1}{B} \sum_{i \in \gamma_k} \mathcal{C}[\nabla f_i(x_k)] +\frac{1}{B} \mathcal{N}(0,C^2\sigma_{\text{DP}}^2 I_d)
\end{equation}

and $\mathcal{C}[\cdot]$ be the clipping function
\begin{equation}\label{dp:eq:clip_App}
    \mathcal{C}[x] = \min\left\{\frac{C}{\norm{x}_2},1\right\}x.
\end{equation}

The iterates of DP-SGD are defined as
\begin{equation}\label{dp:eq:dpsgd_App}\textstyle
    x_{k+1} = x_k - \eta g_k,
\end{equation}

while those of DP-SignSGD are defined as
\begin{equation}\label{dp:eq:dpSignSGD_App}\textstyle
    x_{k+1} = x_k - \eta \sign\left[ g_k\right],
\end{equation}  

where $\sign[\cdot]$ is applied component-wise. The update rule of DP-Adam is defined as follows:
\begin{align}\label{dp:eq:dpadam}
    \begin{split}
        m_{k+1} &= \beta_1 m_k + (1 - \beta_1)\, g_k, \qquad
        \hat{m}_{k+1} = \frac{m_{k+1}}{1 - \beta_1^{\,k+1}}, \\
        v_{k+1} & = \beta_2 v_k + (1-\beta_2)\,(g_k \odot g_k), \qquad
        \hat{v}_{k+1} = \frac{v_{k+1}}{1 - \beta_2^{\,k+1}}, \\
        x_{k+1} &= x_k - \eta\, \frac{\hat{m}_{k+1}}{\sqrt{\hat{v}_{k+1}} + \epsilon},
    \end{split}
\end{align}
where $g_k$ is the privatized stochastic gradient and is defined in Equation~\ref{dp:eq:privategrad_App}.

\paragraph{Hyperparameters.}\label{dp:par:hyperparam}

Unless stated otherwise, we fix the following hyperparameters in our experiments: for IMDB, StackOverflow and MovieLens respectively, we train for $100, 50, 50$ epochs with batch size $B = 64$. The choice of batch size follows the setting in~\citep{li2023stp}. We also aimed to avoid introducing unnecessary variability, keeping the focus on the direction suggested by our theoretical results. Finally, we set $\delta = 10^{-5},10^{-6}, 10^{-6}$, corresponding to the rule $\delta = 10^{-k}$, where $k$ is the smallest integer such that $10^{-k} \leq 1/n$ for the training dataset size $n$.

\paragraph{Protocol A.} We perform a grid search on  \textit{learning rate} $\eta = \{0.001, 0.01, 0.1, 1,3, 5, 10\}$ and \textit{clipping threshold} $C=\{0.1,0.25, 0.5, 1, 2, 3, 5\}$ for DP-SGD, DP-SignSGD and DP-Adam on both datasets, using $\sigma_{DP} = 1$: this gives $\varepsilon=2.712$ and $\varepsilon=0.424$ for IMDB and StackOverflow respectively. For MovieLens we use the same hyperparameters grid, but for the noise multiplier we use instead $\sigma_{DP} = 0.5$, which yields $\varepsilon = 1.329$. We summarize the best set of hyperparameters for each method on both datasets in Table~\ref{dp:tab:hyperparam}.

\begin{table}[ht]
\centering
\renewcommand{\arraystretch}{1.3} 
\setlength{\tabcolsep}{12pt}      

\begin{tabular}{lccc}
\hline
\textbf{Dataset} & \textbf{DP-SGD} & \textbf{DP-SignSGD} & \textbf{DP-Adam} \\
\hline
IMDB          & (5, 0.5)     & (0.1, 0.5)    & (0.1, 0.5) \\
StackOverflow & (3, 0.25)    & (0.01, 0.5)   & (0.01, 0.5) \\
MovieLens & (0.1, 2)    & (0.001, 3)   & (0.001, 1) \\
\hline
\end{tabular}
\caption{Tuned hyperparameters for different methods across the two datasets. The values refer to (learning rate, clipping parameter); For DP-Adam we also used $\beta_1 = 0.9,\beta_2 = 0.999$ and adaptivity $\epsilon = 10^{-8}$ in both cases.}
\label{dp:tab:hyperparam}
\end{table}

\paragraph{Protocol B.}\label{dp:par:protocolB} For each noise multiplier, we tune a new pair of learning rate and clipping parameter by performing a grid search. \textbf{IMDB}: For DP-SignSGD and DP-Adam, we consider the following learning rates $\eta = \{0.01,\,0.05,\,0.10,\,0.15,\,0.22,\,0.27,\,0.33,\,0.38,\,0.44,\,0.50\}$ and clipping thresholds $C = \{0.05,\,0.1,\,0.25,\,0.5\}$, while for DP-SGD we consider a different range of learning rates $\eta = \{0.5,\,0.7,\,1.0,\,1.5,\,2.0,\,2.5,\,3.0,\,3.5,\,4.0,\,4.5,\,5.0,\,5.5,\,6.0\}$ and $C = \{0.1,\,0.25,\,0.5\}$. This tuning is designed to identify the best hyperparameters across a broad range of privacy budgets $\varepsilon = \{0.01,\,0.2,\,0.4,\,0.6,\,0.8,\,1.0,\,1.2,\,1.4,\,1.6,\,1.8,\,2.0\}$, which correspond to the following noise multipliers: $\{271.23,\,13.56,\,6.78,\,4.52,\,3.39,\,2.71,\,2.26,\,1.94,$ $\,1.70,\,1.51,\,1.36\}$. \textbf{StackOverflow}: For DP-Adam we consider the following learning rates $\{0.001,\, 0.003,\, 0.005,\, 0.01,\, 0.03,\, 0.05,\, 0.1,\, 0.5\}$, for DP-SignSGD we add $\{0.008,\, 0.015,\, 0.02,$ $0.03,\, 0.04\}$ to the list, while for DP-SGD we consider a different range of learning rates $\eta = \{0.1,\, 0.5,\, 1.0,$ $2.0,\, 2.5,\, 3.0,\, 3.5,\, 4.0,\, 5.0\}$. For the clipping thresholds we consider $C = \{0.05,\, 0.1,\, 0.25,\, 0.35,\, 0.5,\, 1.0\}$ for every method. This tuning is designed to identify the best hyperparameters across a broad range of privacy budgets $\varepsilon = \{0.01,\,0.2,\,0.4,\,0.6,\,0.8,\,1.0,$ $1.2,\,1.4\}$, which correspond to the following noise multipliers: $\{42.384,\, 2.119,\, 1.060,\, 0.706,$ $ 0.530,\, 0.424,\, 0.353,\, 0.303\}$. \textbf{MovieLens}: For DP-SignSGD and DP-Adam, we consider the following learning rates $\eta = \{0.0001,\, 0.0003,\, 0.001,\, 0.003,\, 0.01,\, 0.03,\, 0.1,\, 0.3,\, 1,\, 3\}$ and clipping thresholds $C = \{0.1,\,0.25,\,0.5,\,1.0,\, 2.0,\, 3.0\}$, while for DP-SGD we consider a different range of learning rates $\eta = \{ 0.01,\, 0.03,\, 0.05,\, 0.1,\, 0.3,\, 0.5,\, 1\}$ and $C = \{0.1,\,0.25,\,0.5,\,1.0,\, 2.0,\, 3.0\}$. This tuning is designed to identify the best hyperparameters across a broad range of privacy budgets $\varepsilon = \{0.01,\, 0.05,\, 0.1,\, 0.2,\, 0.5,\, 1\}$, which correspond to the following noise multipliers: $\{66.48,\, 13.30,\, 6.65,\, 3.32,\, 1.33,\, 0.66\}$.

\begin{figure}
    \centering
    {\includegraphics[width=0.99\linewidth]{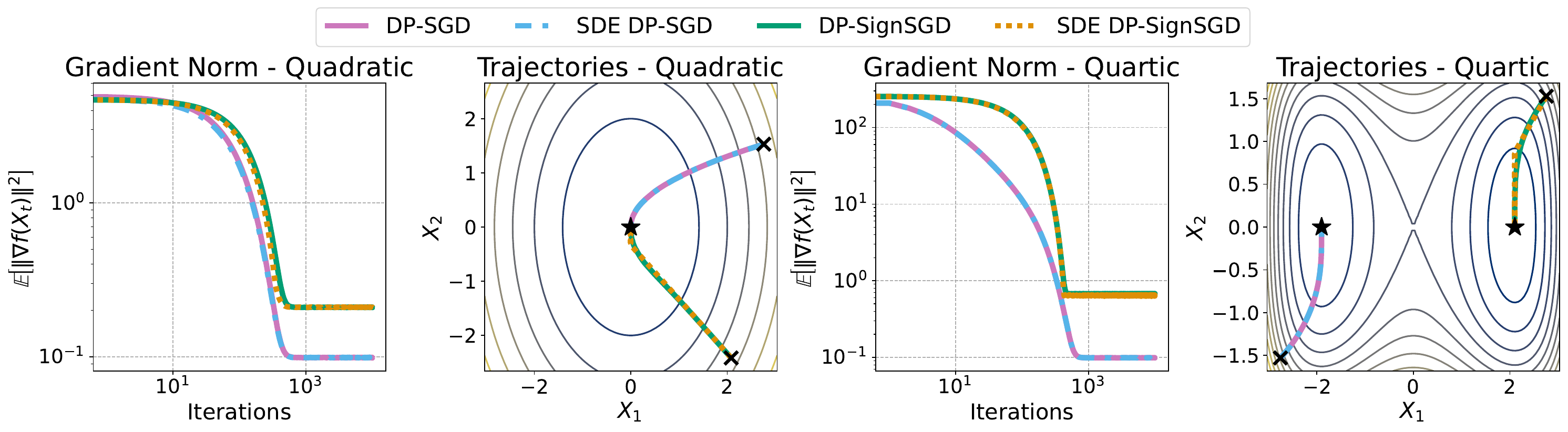}}
    \caption{Consistent with Theorem~\ref{dp:thm:sdesgd} and Theorem~\ref{dp:thm:sdesign}, we empirically validate that the SDEs of DP-SGD and DP-SignSGD model their respective optimizers. For a convex quadratic function (\textbf{left two panels}) and a non-convex quartic function (\textbf{right two panels}), the SDEs accurately track both the trajectories and the gradient norm of the corresponding algorithms, averaged over 200 runs.}
    \label{dp:fig:sdevalidation}
\end{figure}

\subsection{DP-SGD and DP-SignSGD: SDE Validation (Figure~\ref{dp:fig:sdevalidation}).}

In this section, we describe how we validated the SDE models derived in Theorem~\ref{dp:thm:sdesgd} and Theorem~\ref{dp:thm:sdesign} (Figure~\ref{dp:fig:sdevalidation}). In line with works in the literature \citep{compagnoni2025adaptive, compagnoni2025unbiased}, we optimize a quadratic and a quartic function. We run both DP-SGD and DP-SignSGD, calculating the full gradient and injecting noise as described in Assumption~\ref{dp:ass:Noise}. Similarly, we integrate our SDEs using the Euler-Maruyama algorithm (See, e.g.,~\citep{compagnoni2025adaptive}, Algorithm 1) with $\Delta t=\eta$. Results are averaged over $200$ repetitions. For each of the two functions, the details are presented in the following paragraphs.

\textbf{Quadratic function}: We consider the quadratic function $f(x) = \tfrac{1}{2}x^\top H x$, with $H$ diagonal and $H = 0.1 \diag(2,1,\dots,1)$, in dimension $d=1024$. The clipping parameter is set to $C=5$, and each algorithm is run for $T=10000$ iterations. The gradient noise scale is $\sigma_\gamma = 1/\sqrt{d}$. The learning rate is $\eta = 0.1$ for DP-SGD and $\eta = 0.01$ for DP-SignSGD. The differential privacy parameters are $(\varepsilon,\delta,q) = (5,10^{-4},10^{-4})$, corresponding to a noise multiplier of $\sigma_{DP}=0.03$. The initial point is sampled as $x_0 = \tfrac{50}{\sqrt{d}}\mathcal{N}(0,I_d)$, using an independent seed for each method. In this experiment and in all the following where we use a Student's $t$, we use $\nu=1$.

\textbf{Quartic function}: We also test on the quartic function $f(x) = \tfrac{1}{2}\sum_{i=0}^{d-1} H_{ii}x_i^2 + \tfrac{\lambda}{4}\sum_{i=0}^{d-1} x_i^4 - \tfrac{\xi}{3}\sum_{i=0}^{d-1} x_i^3$, where $H = \diag(-2,1,\dots,1)$, $\lambda=0.5$, and $\xi=0.1$. The problem dimension, clipping, and number of iterations are the same: $d=1024$, $C=5$, $T=10000$, with gradient noise $\sigma_\gamma = 1/\sqrt{d}$. Both methods use a learning rate of $\eta = 0.01$. The differential privacy parameters are $(\varepsilon,\delta,q) = (5,10^{-4},10^{-4})$ for DP-SGD and $(5,10^{-4},2\times 10^{-4})$ for DP-SignSGD, corresponding to noise multipliers $\sigma_{DP}=0.03$ and $\sigma_{DP}=0.06$, respectively. Initialization is $x_0 = \tfrac{50}{\sqrt{d}}\mathcal{N}(0,I_d)$ for DP-SGD and $y_0=-x_0$ for DP-SignSGD.

\begin{figure}
    \centering
    \includegraphics[width=0.49\linewidth]{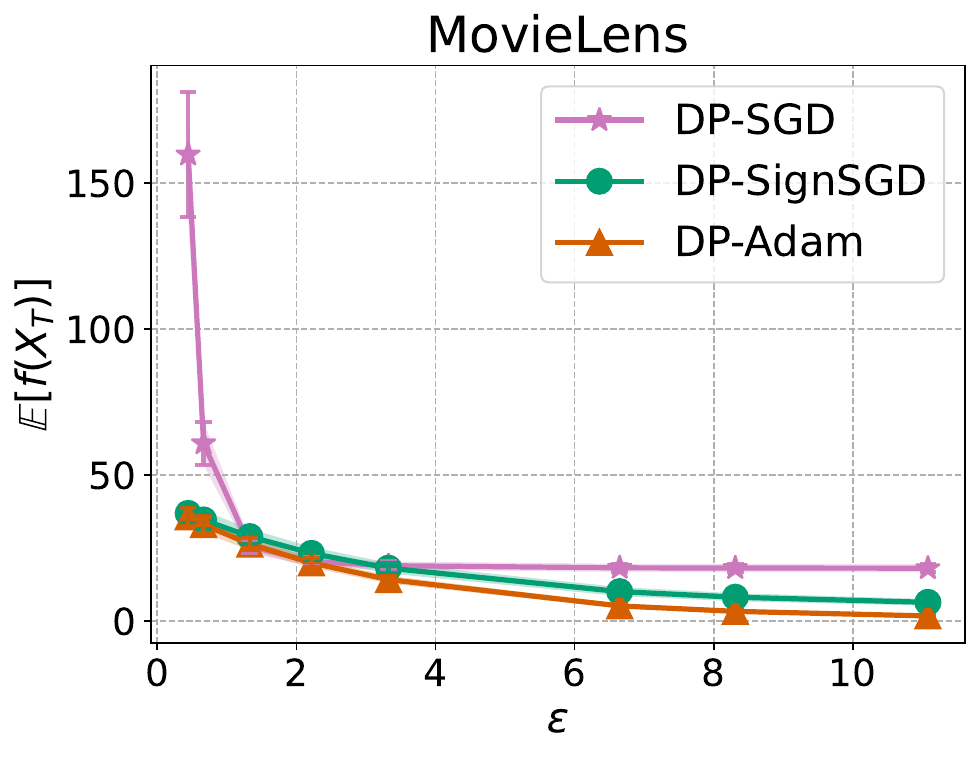}
    
    \caption{Empirical validation of the privacy-utility trade-off predicted by 
    Theorem~\ref{dp:thm:lossbound_sgd} and Theorem~\ref{dp:thm:lossbound_sign}, comparing DP-SGD, DP-SignSGD, and DP-Adam: Our focus is on verifying the functional dependence of the asymptotic loss levels in terms of $\varepsilon$. Train MSE for matrix factorization on MovieLens-100k confirms the same pattern: the utility of DP-SGD scales as $\tfrac{1}{\varepsilon^2}$, while the utility of DP-SignSGD scales linearly as $\tfrac{1}{\varepsilon}$. We observe that the insights obtained for DP-SignSGD extend to DP-Adam as well as to the test loss.}
    
    \label{dp:fig:nm_scaling_movielens}
\end{figure}

\subsection{Asymptotic Loss Bound (Figures~\ref{dp:fig:nm_scaling},~\ref{dp:fig:nm_scaling_movielens} and~\ref{dp:fig:nm_scaling_test})}\label{dp:sec:fig1}

This section refers to Figure~\ref{dp:fig:nm_scaling}, Figure~\ref{dp:fig:nm_scaling_movielens} and Figure~\ref{dp:fig:nm_scaling_test}. We consider four different scenarios: A quadratic function, IMDB, StackOverflow and MovieLens. Each setup is optimized using DP-SGD, DP-SignSGD, and DP-Adam, and we plot the final averaged training loss across a range of privacy levels. In the left panel, we include the exact bounds from Theorem~\ref{dp:thm:lossbound_sgd} and Theorem~\ref{dp:thm:lossbound_sign} to show agreement with theory; in the central and right panels, we compare the final losses with the trends in $\varepsilon$ predicted by the same theorems. Experimental details are as follows.

\textbf{Quadratic}: $f(x)=\tfrac{1}{2}x^\top H x$, $H=10 I_d$; $d=1024$, $C=5$, $T=50000$, $\sigma_\gamma = 0.01$; learning rate $\eta=0.01\cdot \eta_t$ with $\eta_t=(1+\eta t)^{-0.6}$ (a decaying schedule for stability; our theory assumes constant $\eta$, so we use this toy experiment for qualitative validation); Adam parameters: $\beta_1=0.9,\beta_2=0.999,\epsilon=10^{-8}$. We used $9$ noise multipliers, linearly spaced from $0$ to $2$, which with $q=10^{-4},\delta=10^{-4}$ correspond to $\varepsilon \in \{\infty,\, 6.78,\,2.38,\,1.19,\,0.79,\,0.59,\,0.48,\,0.40,\,0.34\}$.

\textbf{IMDB}:  Hyperparameters are given in Table~\ref{dp:tab:hyperparam}. We performed 10 runs for each noise multiplier $\{0.5,\,1.0,\,2.0,\,4.0,\,6.0,\,8.0,\,10.0,\,12.0\}$, yielding the following values for $\varepsilon$ $\{5.425,\,2.712,\,1.356,\,0.678,$ $0.452,\,0.339,\,0.271,\,0.226\}$, respectively. We report the average training and test loss of the final epoch with confidence bounds (Figure~\ref{dp:fig:nm_scaling} and Figure~\ref{dp:fig:nm_scaling_test}).

\textbf{StackOverflow}: Hyperparameters are given in Table~\ref{dp:tab:hyperparam}. We performed 3 runs using for each noise multipliers $\{0.1,\,0.3,\,0.5,\,1.0,\,2.0,\,4.0,\,6.0,\,8.0\}$, yielding the following values for $\varepsilon \in \{4.238,\,1.413,$ $0.848,\,0.424,\,0.212,\,0.106,\,0.071,\,0.053\}$, respectively. We report the average training and test loss of the final epoch with confidence bounds (Figure~\ref{dp:fig:nm_scaling} and Figure~\ref{dp:fig:nm_scaling_test}).

\textbf{MovieLens}: Hyperparameters are given in Table~\ref{dp:tab:hyperparam}. We performed 10 runs for each noise multiplier $\{0.06,\, 0.08,\, 0.1,\, 0.2,\, 0.3,\,  0.5,\, 1.0,\, 1.5\}$, yielding the following values for $\varepsilon$ $\{11.079,\, 8.310,\, 6.648,\, 3.324,$ $ 2.216,\, 1.329,\, 0.665,\, 0.443\}$, respectively. We report the average training and test loss of the final epoch with confidence bounds (Figure~\ref{dp:fig:nm_scaling_movielens}).

\begin{figure}
    \centering
    \includegraphics[width=0.99\linewidth]{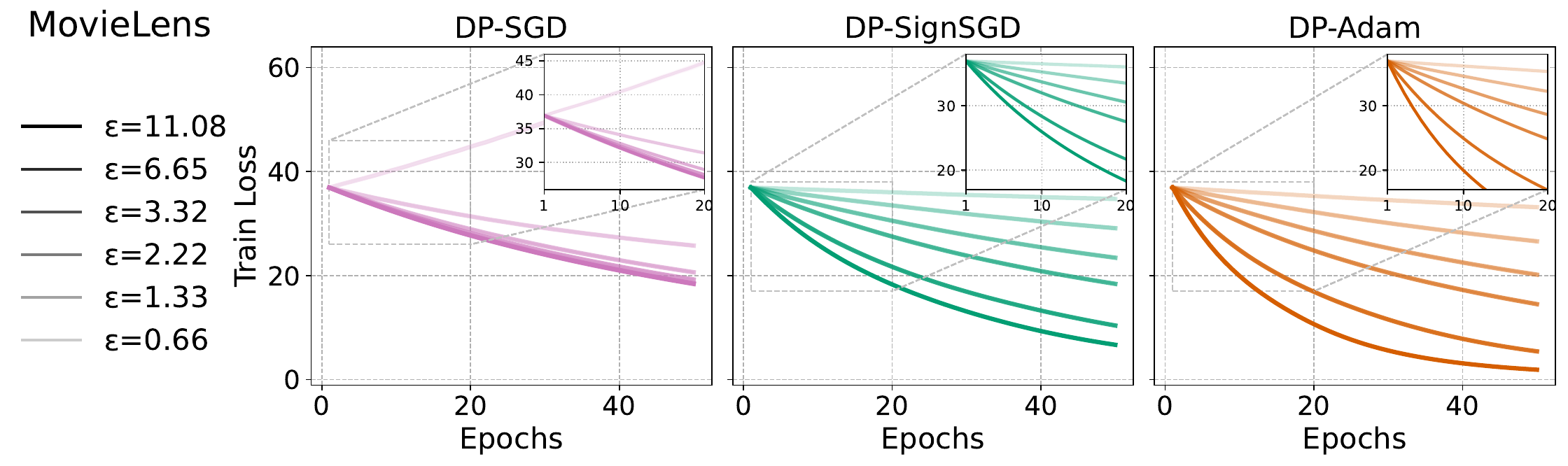}
    \caption{Empirical validation of the convergence speeds predicted by Theorem~\ref{dp:thm:lossbound_sgd} and Theorem~\ref{dp:thm:lossbound_sign}. We compare DP-SGD, DP-SignSGD, and DP-Adam as we optimize a non-convex matrix factorization problem on the MovieLens dataset. We verify that when DP-SGD converges, its speed is unaffected by $\varepsilon$. As expected, it diverges when $\varepsilon$ is too small. Regarding DP-SignSGD and DP-Adam, they are faster when $\varepsilon$ is large and never diverge even when this is small.}
    \label{dp:fig:speed_movielens}
\end{figure}

\subsection{Convergence Speed Analysis (Figure~\ref{dp:fig:speed} and~\ref{dp:fig:speed_movielens})}\label{dp:sec:fig2}

This section refers to Figure~\ref{dp:fig:speed} and Figure~\ref{dp:fig:speed_movielens}. We consider three different scenarios: IMDB, StackOverflow and MovieLens. Each setup is optimized using DP-SGD, DP-SignSGD, and DP-Adam and six different privacy levels: We plot the average trajectories of the training losses and observe that, when it converges, the convergence speed of DP-SGD does not depend on the level of privacy, while the two adaptive methods are more resilient to the demands of high levels of privacy, but their convergence speed changes for every $\varepsilon$, as predicted in Theorem~\ref{dp:thm:lossbound_sign}.

\textbf{IMDB}:  Hyperparameters are given in Table~\ref{dp:tab:hyperparam}. We performed 10 runs for each noise multiplier $\{ 0.8,\, 1.0,\, 1.2,\, 1.6,\, 4.0,\, 6.0\}$ and corresponding epsilons $\{3.390,\,2.712,\,2.260,\,1.695,0.678,0.452\}$. We report the average trajectories of the training loss with confidence bounds (Figure~\ref{dp:fig:speed}).

\textbf{StackOverflow}:  Hyperparameters are given in Table~\ref{dp:tab:hyperparam}. We performed 3 runs for each noise multiplier $\{0.37,\, 0.5,\, 0.64,\, 1.19,\, 1.46,\, 1.73\}$ and corresponding epsilons $\{1.146,\, 0.848,\, 0.662,\, 0.356,$ $0.290,\, 0.245\}$. We report the average trajectories of the training loss with confidence bounds (Figure~\ref{dp:fig:speed}).

\textbf{MovieLens}:  Hyperparameters are given in Table~\ref{dp:tab:hyperparam}. We performed 10 runs for each noise multiplier $\{ 0.06,\,0.1,\,0.2,\,0.3,\,0.5,\,1.0\}$ and corresponding epsilons $\{11.080,\,6.648,\,3.324,\,2.216,\,1.330,\,0.665\}$. We report the average trajectories of the training loss with confidence bounds (Figure~\ref{dp:fig:speed_movielens}).

\begin{figure}
    \centering
    \includegraphics[width=0.6\linewidth]{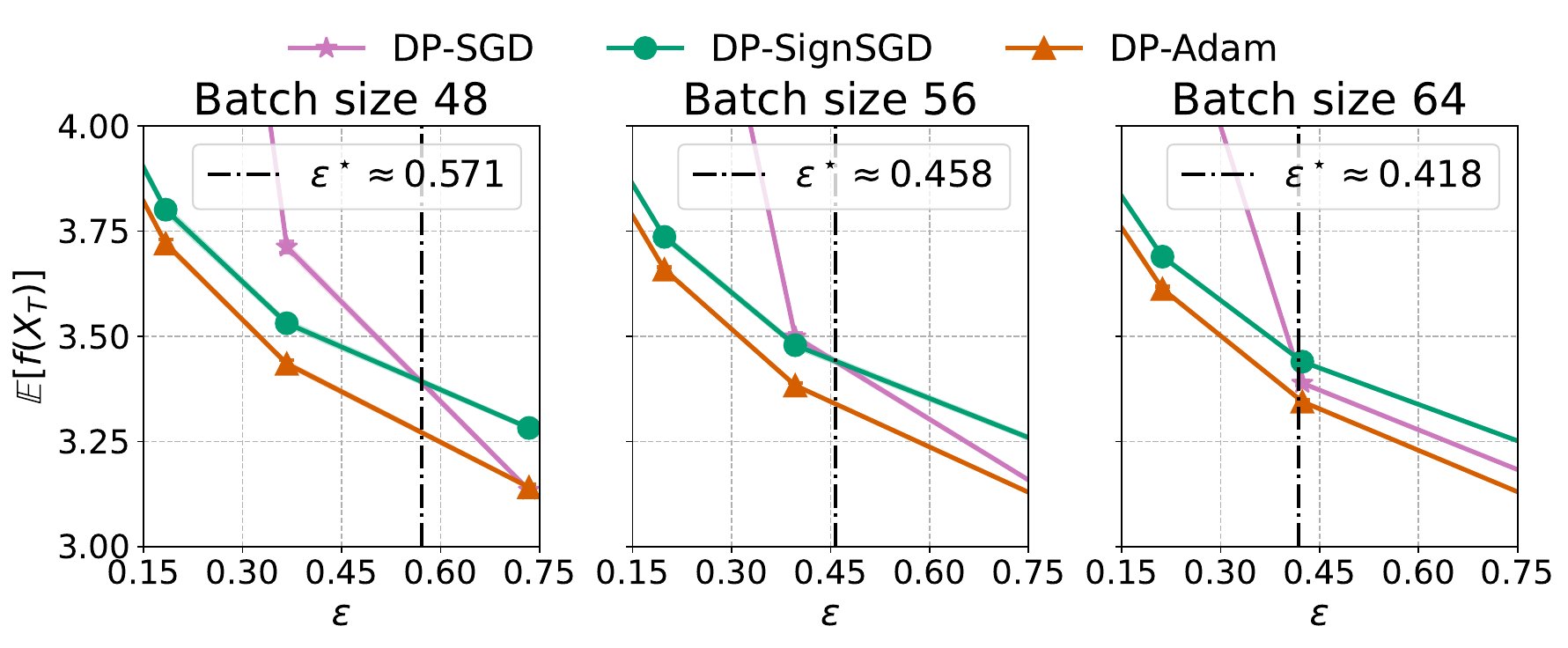}
    \includegraphics[width=0.6\linewidth]{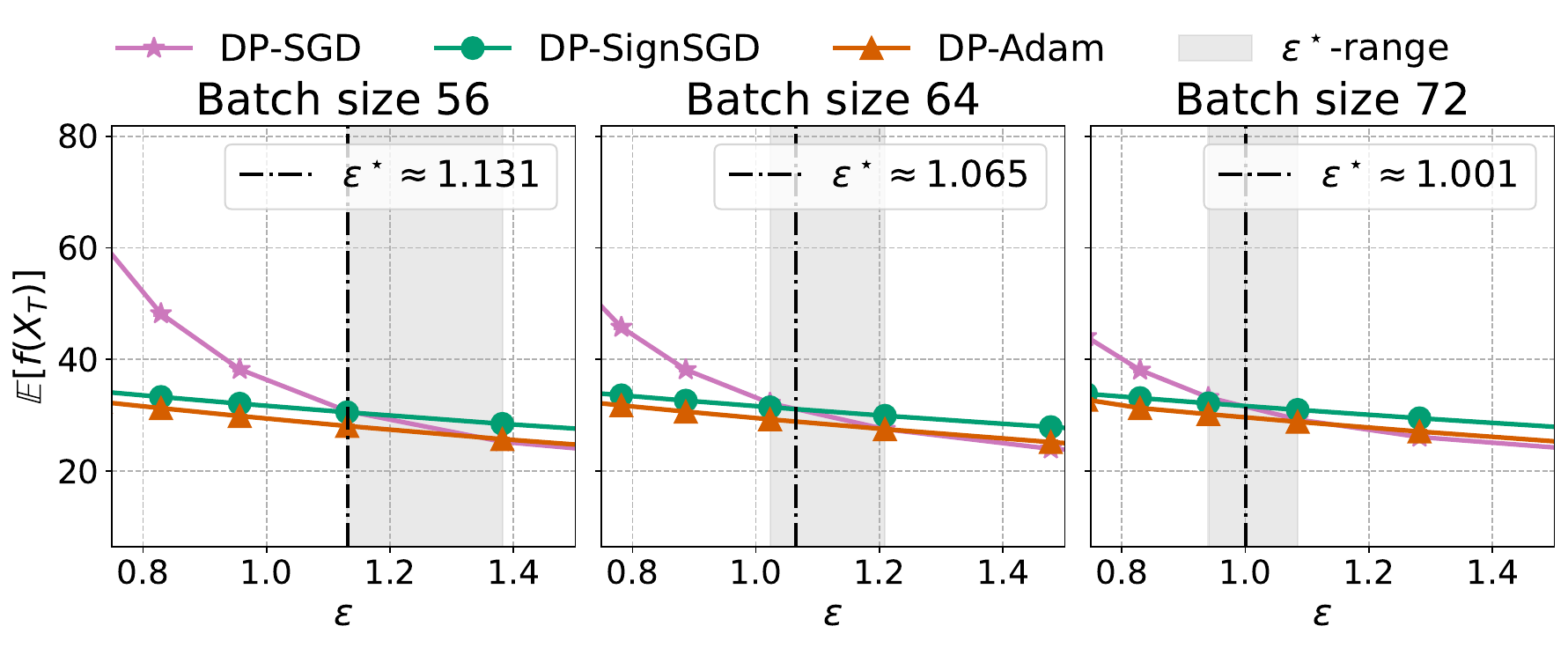}
    \caption{(\textbf{Top Row}) StackOverflow and (\textbf{Bottom Row}) MovieLens: From left to right, we decrease the batch noise, i.e., increase the batch size, taking values $B=48,\,56,\,64$: As per Theorem~\ref{dp:thm:eps_star}, the privacy threshold $\varepsilon^\star$ that determines when DP-SignSGD is more advantageous than DP-SGD shifts to the left. This confirms that if there is more noise due to the batch size, less privacy noise is needed for DP-SignSGD to be preferable over DP-SGD.}
    \label{dp:fig:eps_star_sotag}
\end{figure}

\subsection{When Adaptivity Really Matters (Figure~\ref{dp:fig:eps_star} and Figure~\ref{dp:fig:eps_star_sotag})}\label{dp:sec:fig3}

This section refers to Figure~\ref{dp:fig:eps_star} and Figure~\ref{dp:fig:eps_star_sotag}. Each setup is optimized using DP-SGD, DP-SignSGD, and DP-Adam. We consider different batch sizes and for each we plot the final loss values for different privacy levels, similarly to Section~\ref{dp:sec:fig1}. We highlight the possible range of $\varepsilon^\star$ and a dash-dotted line to mark its approximate value, suggested by each graph. As predicted by Theorem~\ref{dp:thm:eps_star}, the empirical value of $\varepsilon^\star$ shifts left as we increase the batch size. Experimental details are as follows.

\textbf{IMDB}: Hyperparameters are given in Table~\ref{dp:tab:hyperparam}. We select a wide range of noise multipliers: $\{0.5,\,1.0,\,1.2,\,1.5,\,1.8,\,2.0,\,2.2,\,2.5,\,2.8,\,3.0,\,3.2,\,3.5,\,3.8,\,4.0,\,4.5,\,5.0,\,6.0,\,8.0,\,10.0,\,12.0\}$ and increasing batch sizes $B=\{48,\,56,\,64,\,72,\,80\}$. The corresponding epsilons are

$B=48$: $\{4.698,\,2.349,\,1.879,\,1.566,\,1.342,\,1.174,\,1.044,\,0.940,\,0.854,\,0.783,\,0.723,\,0.671,\,0.626,$\newline $0.587,\,0.522,\,0.470,\,0.391,\,0.294,\,0.235,\,0.196\}$;

$B=56$: $\{5.070,\,2.535,\,2.028,\,1.690,\,1.449,\,1.268,\,1.127,\,1.014,\,0.922,\,0.845,\,0.780,\,0.724,\,0.676,$\newline $0.634,\,0.563,\,0.507,\,0.423,\,0.317,\,0.254,\,0.211\}$;

$B=64$: $\{5.425,\,2.712,\,2.170,\,1.808,\,1.550,\,1.356,\,1.205,\,1.085,\,0.986,\,0.904,\,0.835,\,0.775,\,0.723,$\newline $0.678,\,0.603,\,0.542,\,0.452,\,0.339,\,0.271,\,0.226\}$;

$B=72$: $\{5.740,\,2.870,\,2.296,\,1.913,\,1.640,\,1.435,\,1.276,\,1.148,\,1.044,\,0.957,\,0.883,\,0.820,\,0.765,$\newline $0.717,\,0.638,\,0.574,\,0.478,\,0.359,\,0.287,\,0.239\}$;

$B=80$: $\{6.070,\,3.035,\,2.428,\,2.023,\,1.734,\,1.517,\,1.349,\,1.214,\,1.104,\,1.012,\,0.934,\,0.867,\,0.809,$\newline $0.759,\,0.674,\,0.607,\,0.506,\,0.379,\,0.303,\,0.253\}$.

For each batch size, we performed 10 runs and plotted the average final value of the Train Loss and the empirical $\varepsilon^\star$: these observed values follow the direction indicated in Theorem~\ref{dp:thm:eps_star}. For visualization purposes, we show only a smaller window of $\varepsilon$ values satisfying $0.75\le \varepsilon\le 1.25$.

\textbf{StackOverflow}: Due to the higher computational cost required, with our limited resources we managed to select only a restricted range of noise multipliers: $\{0.1,\, 0.3,\, 0.5,\, 1.0,\, 2.0,\, 4.0,\, 6.0\}$ and batch sizes: $\{48,\,56,\,64\}$. The corresponding epsilons are

$B=48$: $\{1.223,\,0.734,\,0.367,\,0.184,\,0.092,\,0.061,\,0.046\}$;

$B=56$: $\{1.322,\,0.793,\,0.396,\,0.198,\,0.099,\,0.066,\,0.050\}$;

$B=64$: $\{1.413,\,0.848,\,0.424,\,0.212,\,0.106,\,0.071,\,0.053\}$.

For each batch size, we performed 3 runs and plotted the average final value of the Train Loss and the empirical $\varepsilon^\star$: these observed values follow the direction indicated in Theorem~\ref{dp:thm:eps_star}. For visualization purposes, we show only a smaller window of $\varepsilon$ values satisfying $0.15\le \varepsilon\le 0.75$.

\textbf{MovieLens}: Hyperparameters are given in Table~\ref{dp:tab:hyperparam}. We select a wide range of noise multipliers: $\{0.15,\,0.25,\,0.35,\,0.45,\,0.55,\,0.65,\,0.75,\,0.85,\,0.95\}$ and batch sizes $\{56,\,64,\,72\}$. The corresponding epsilons are

$B=56$: $\{4.146,\,2.487,\,1.777,\,1.382,\,1.131,\,0.957,\,0.829,\,0.732,\,0.655\}$;

$B=64$: $\{4.432,\,2.659,\,1.899,\,1.477,\,1.209,\,1.023,\,0.886,\,0.782,\,0.700\}$;

$B=72$: $\{4.700,\,2.820,\,2.014,\,1.567,\,1.282,\,1.085,\,0.940,\,0.829,\,0.742\}$.

For each batch size, we performed 10 runs and plotted the average final value of the Train Loss and the empirical $\varepsilon^\star$: these observed values follow the direction indicated in Theorem~\ref{dp:thm:eps_star}. For visualization purposes, we show only a smaller window of $\varepsilon$ values satisfying $0.75\le \varepsilon\le 1.5$.

\begin{figure}
    \centering
    \includegraphics[width=0.9\linewidth]{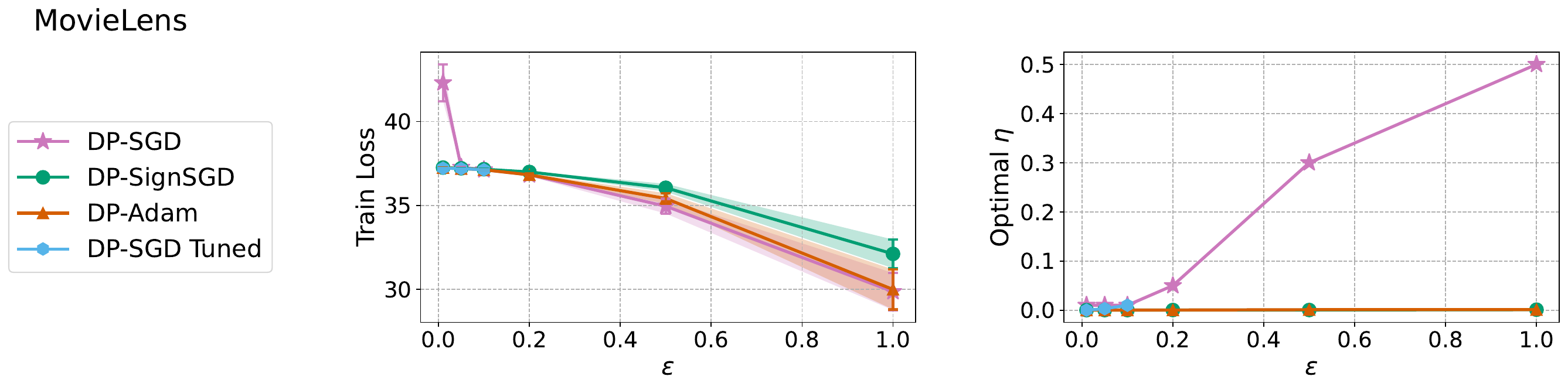}
    \caption{Empirical verification of Theorem~\ref{dp:thm:sgd_opt} and Theorem~\ref{dp:thm:signsgd_opt} under Protocol B on the MovieLens dataset. We tune $(\eta, C)$ of each optimizer for each~$\varepsilon$ and confirm that: $i)$ all methods achieve comparable performance across privacy budgets; $ii)$ the optimal $\eta$ of DP-SGD scales linearly with~$\varepsilon$, while that of adaptive methods is essentially $\varepsilon$-independent; $iii)$ failing to sweep over the ``best'' range of learning rates causes DP-SGD to severely underperform, whereas adaptive methods are resilient. On the \textbf{left}, DP-SGD degrades sharply for small $\varepsilon$. Indeed, the \textbf{right} panel shows that the selected optimal $\eta$ flattens out, while the theoretical one would have linearly decayed more: The ``best'' $\eta$ was simply missing from the grid. \emph{A posteriori}, re-running the sweep with a larger grid (DP-SGD Tuned) recovers the scaling law and matches the performance of adaptive methods.}
    \label{dp:fig:protocolB_movielens}
\end{figure}

\subsection{Best-Tuned Hyperparameters (Figures~\ref{dp:fig:ProtocolB} and~\ref{dp:fig:protocolB_movielens})}\label{dp:sec:fig4}

This section refers to Figure~\ref{dp:fig:ProtocolB} and Figure~\ref{dp:fig:protocolB_movielens}. On top of the hyperparameter sweep performed described in Section~\ref{dp:par:hyperparam}, we additionally tune DP-SGD for the smaller values of $\varepsilon$. As predicted by Theorem~\ref{dp:thm:sgd_opt}, the optimal learning rate for DP-SGD scales with $\varepsilon$, while those of the adaptive methods are almost constant. Furthermore, we observe that once we reach the limits of the hyperparameter grid, DP-SGD loses performance drastically.

\textbf{IMDB}: We additionally tune DP-SGD using $\eta = \{0.001,\, 0.005,\, 0.01,\, 0.05,\, 0.1,\, 0.5\}$ and $C = \{0.1,\,0.25,\, 0.5\}$ and add the corresponding values using the cyan line. On the left, we plot the average of the final 5 train loss values and confidence bound for each method against the privacy budget $\varepsilon$; On the right, we focus on the scaling of the optimal learning rate with respect to $\varepsilon$.

\textbf{StackOverflow}: We additionally tune DP-SGD using $\eta = \{0.001,\, 0.01,\, 0.05\}$ and add the corresponding values using the cyan line. As above, on the left, we plot the average of the final 5 training loss values and confidence bounds for each method against the privacy budget $\varepsilon$; on the right, we focus on the scaling of the optimal learning rate with respect to $\varepsilon$.

\textbf{MovieLens}: We additionally tune DP-SGD using $\eta = \{0.0001,\, 0.0003,\, 0.001,\, 0.003\}$ and add the corresponding values using the cyan line. On the left, we plot the average of the final 5 train loss values and confidence bound for each method against the privacy budget $\varepsilon$; On the right, we focus on the scaling of the optimal learning rate with respect to $\varepsilon$.

\subsection{Stationary Distributions}

\begin{figure}
    \centering
    \includegraphics[width=0.48\linewidth]{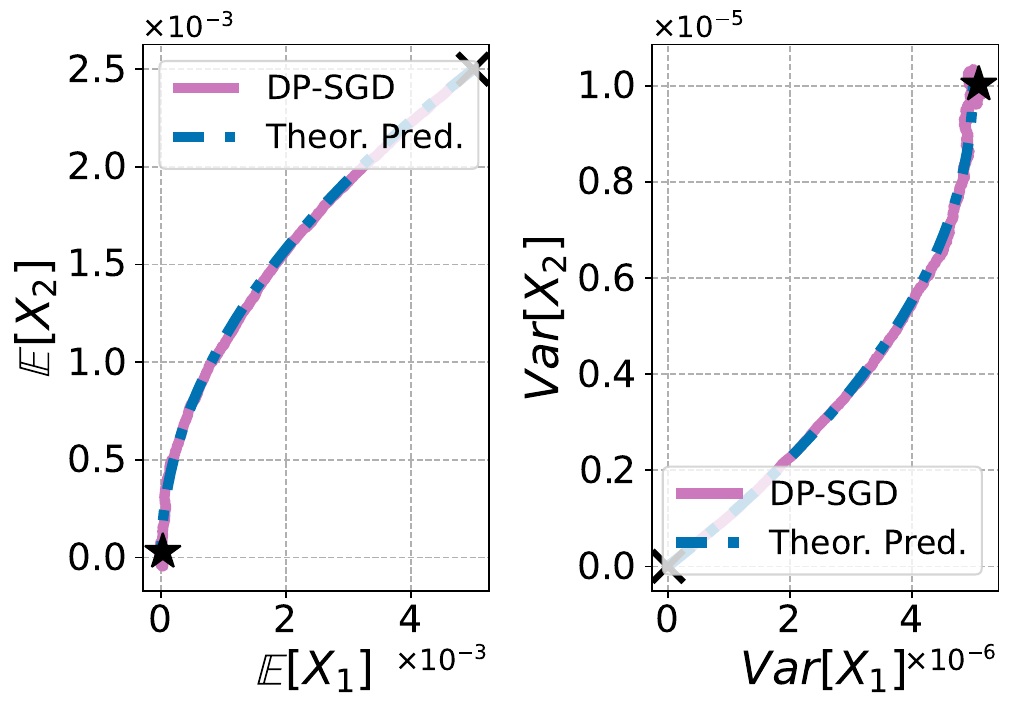}
    \includegraphics[width=0.48\linewidth]{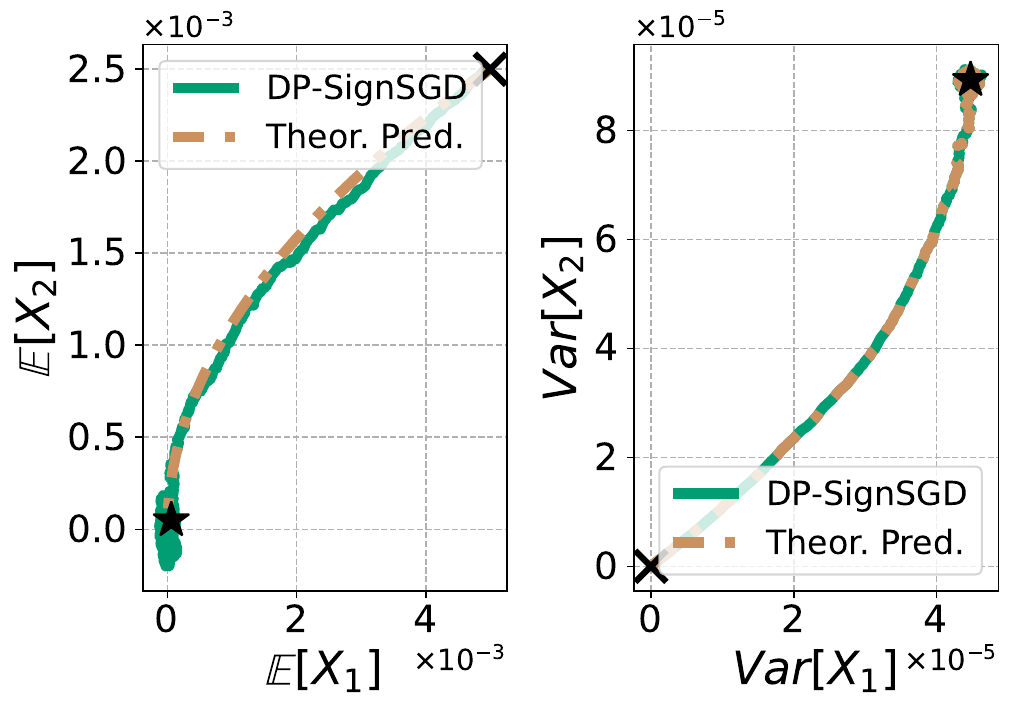}
    \caption{The empirical dynamics of the first and second moments of the iterates $X_t$ of DP-SGD (left two panels) and of DP-SignSGD (right two panels) match that prescribed in Theorem~\ref{dp:thm:statdistr_sgd_formal} and Theorem~\ref{dp:thm:statdistr_sign_formal}, respectively.}
    \label{dp:fig:statdist}
\end{figure}

\begin{figure}
    \centering
    \includegraphics[width=0.355\linewidth]{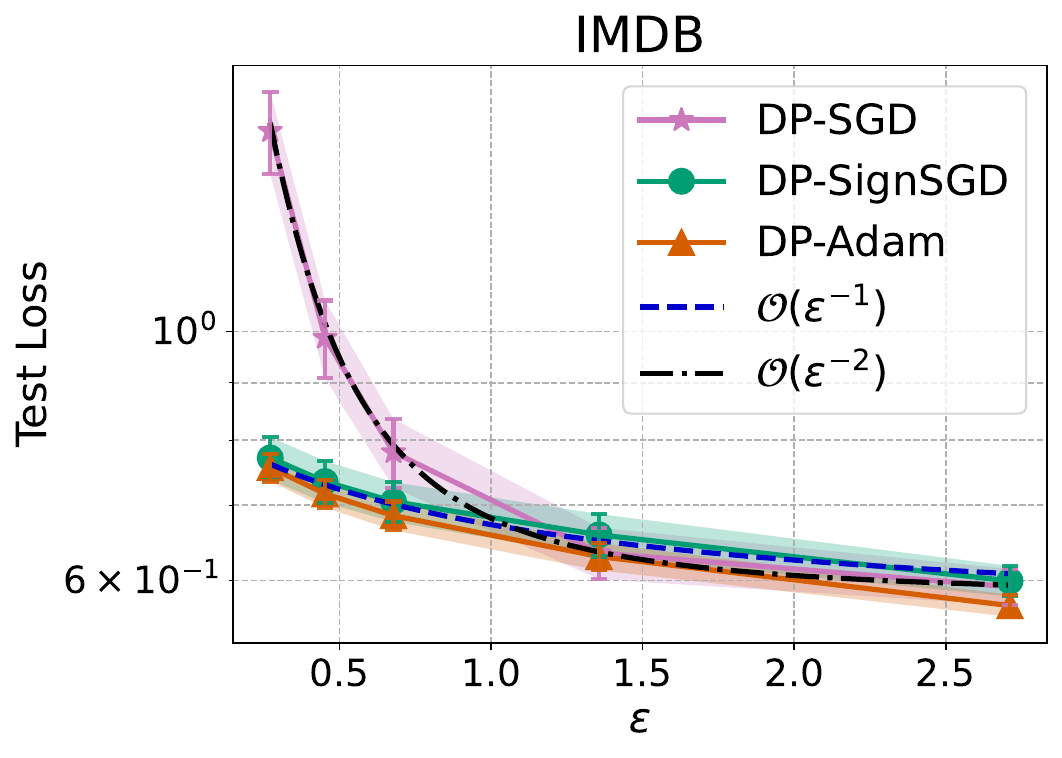}
    \includegraphics[width=0.35\linewidth]{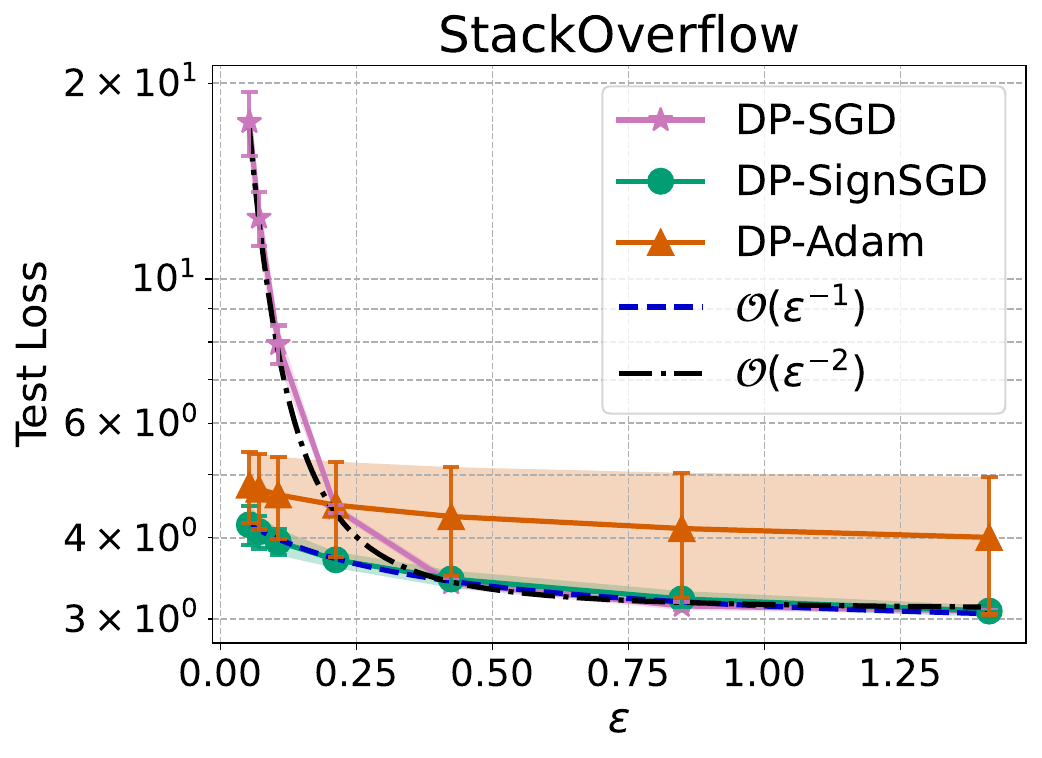}
    \caption{Privacy-utility trade-off on the \emph{test loss}, comparing DP-SGD, DP-SignSGD, and DP-Adam. \textbf{Left:} Logistic regression on the IMDB dataset. \textbf{Right:} Logistic regression on the StackOverflow dataset. In both cases, the empirical scalings predicted by Theorem~\ref{dp:thm:lossbound_sgd} and Theorem~\ref{dp:thm:lossbound_sign} carry over from training to test: DP-SGD follows the $\tfrac{1}{\varepsilon^2}$ trend, while adaptive methods follow the $\tfrac{1}{\varepsilon}$ trend. This demonstrates that not only do our theoretical insights generalize to the widely used DP-Adam, but also extend from \textit{training} to \textit{test} loss.}
\label{dp:fig:nm_scaling_test}
\end{figure}

In this paragraph, we describe how we validated the convergence behavior predicted in Theorem~\ref{dp:thm:statdistr_sgd_formal} and Theorem~\ref{dp:thm:statdistr_sign_formal}. To produce Figure~\ref{dp:fig:statdist}, we run both DP-SGD and DP-SignSGD on $f(x)=\tfrac{1}{2}x^\top H x$, where $H=\diag(2,1)$, $x_0 = (0.01,\, 0.005)$, $\eta=0.001$, $\sigma_\gamma = \sigma_{DP} = 0.1$, $C=5$. We average over $20000$ runs and plot the evolution of the moments compared to the theoretical prediction provided in Theorem~\ref{dp:thm:statdistr_sgd_formal} and Theorem~\ref{dp:thm:statdistr_sign_formal}.

\subsection{Additional Results --- Test Loss}

Interestingly, the insights provided in Theorem~\ref{dp:thm:lossbound_sgd} and Theorem~\ref{dp:thm:lossbound_sign} regarding both the asymptotic bound and the convergence speed extend, in practice, also to the test loss. In the same set-up of Section~\ref{dp:sec:fig1}, we plot the asymptotic values of the Test Loss and interpolate with $\bigo(1/\varepsilon)$ and $\bigo(1/\varepsilon^2)$ to show that they match the predicted scaling.

\begin{figure}
    \centering
    \includegraphics[width=0.8\linewidth]{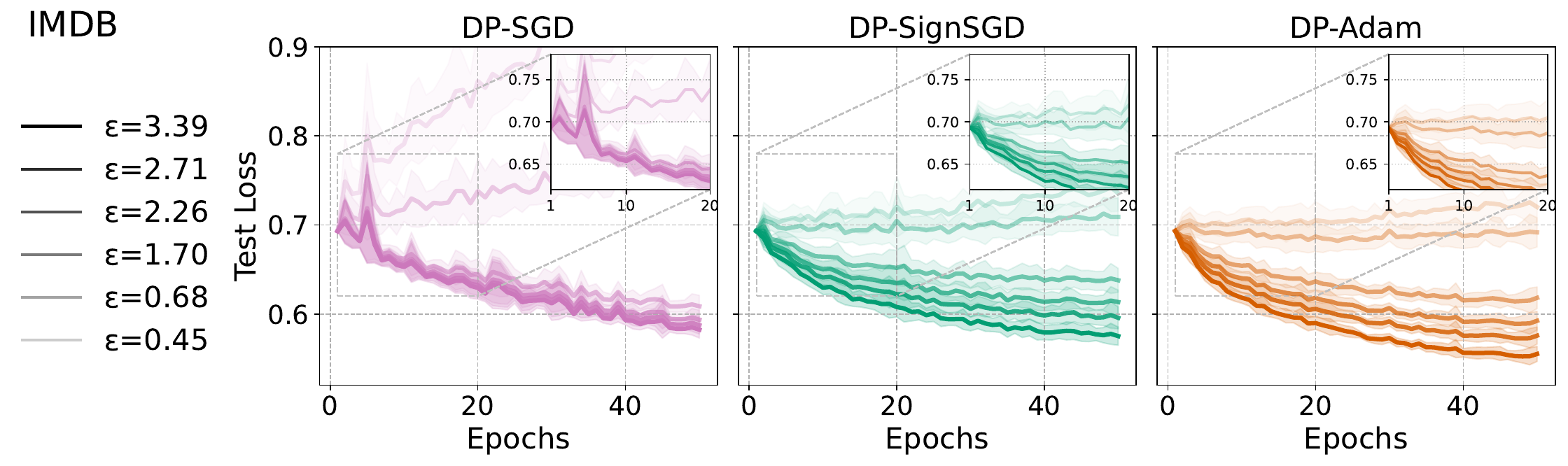}\\
    \includegraphics[width=0.8\linewidth]{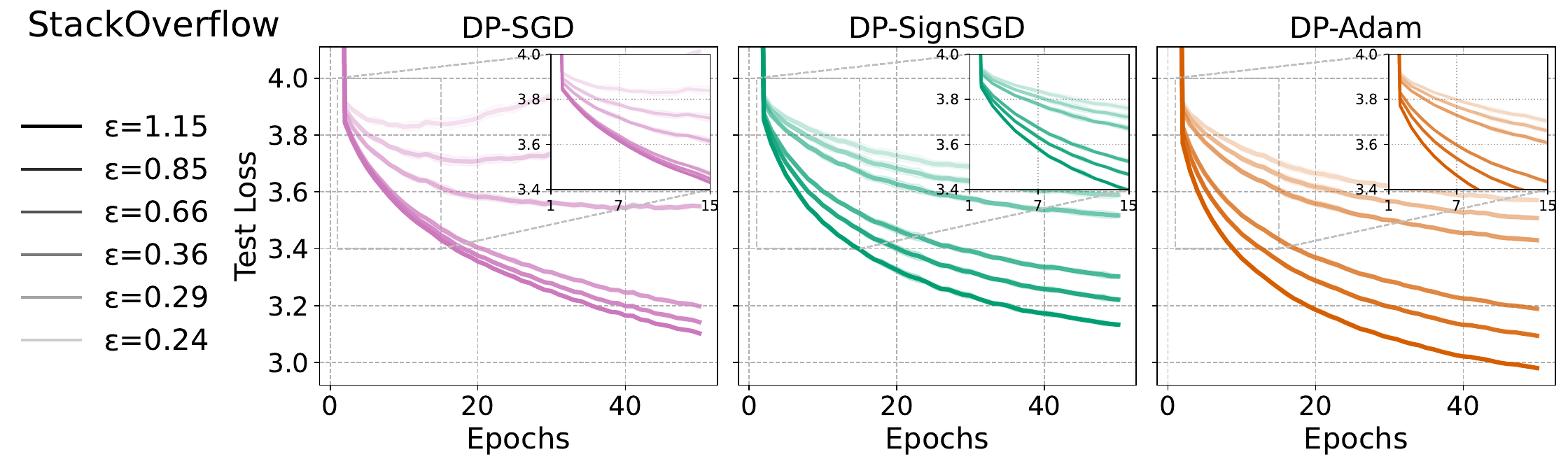}
    \caption{We compare the Test Loss of DP-SGD, DP-SignSGD, and DP-Adam as we train a logistic regression on the IMDB dataset (\textbf{Top Row}) and on the StackOverflow dataset (\textbf{Bottom Row}).}
    \label{dp:fig:speed_test_loss}
\end{figure}

Similarly, in the same set-up as Section~\ref{dp:sec:fig2}, we plot the trajectories of the Test Loss (Figure~\ref{dp:fig:speed_test_loss}): we observe that once again the convergence speed of DP-SGD is not affected by the choice of $\varepsilon$, while adaptive methods clearly present different $\varepsilon$-dependent rates.

\chapter[Appendix for Chapter~\ref{chap:compression}: Distributed Learning with Compression]{Appendix for Chapter~\ref{chap:compression}: Distributed Learning with Compression}
\label{app:compression}


\section{Theoretical Framework - Weak Approximation}\label{dcsgd:sec:theor}

The weak-approximation machinery used in this appendix is centralized in Appendix~\ref{app:weak_approximation_framework}: the polynomial-growth $\bigO(\eta^p)$ convention is stated in Eq.~\ref{app:eq:polynomial_growth_big_o}, the one-step moment expansion for small-noise SDEs is Lemma~\ref{app:lem:small_noise_sde_moments}, and the local-to-global weak-approximation theorem is Theorem~\ref{app:thm:milstein_moment_matching}.

The sign-map regularity lemmas that are also used in Appendix~\ref{app:adaptive} are centralized in Section~\ref{app:shared_sign_regularities}; they are Lemmas~\ref{app:lem:smooth_density_regularities} and~\ref{app:lem:sqrt_derivative_bounds}.  The rest of this appendix contains only distributed/compression-specific assumptions and derivations.

\subsection{Assumptions.}\label{dcsgd:sec:AllAss}

The assumptions below are the optimizer-specific conditions used to apply the weak-approximation framework to the distributed algorithms.  They are stated separately because DSGD, DCSGD, and DSignSGD require different regularity properties of the gradient noise and of the compression-induced covariance.

\paragraph{DSGD.}
For DSGD, we assume that each covariance matrix $\Sigma_i(x)$ is positive definite and that its square root $\sqrt{\Sigma_i}(x)$ belongs to $G$ together with its derivatives, is Lipschitz, is bounded, and satisfies affine growth, as in \citet{Malladi2022AdamSDE}.

\paragraph{DCSGD.}
In addition to the DSGD assumptions, DCSGD uses the following conditions.  First, for every $x$, the gradient noise admits a strictly positive density $g_x$, and the map $(x,y)\mapsto g_x(y)$ belongs to $C^8(\mathbb{R}^n\times\mathbb{R}^n)$, with all partial derivatives up to order $8$ integrable in $y$ and uniformly bounded in $x$ in $L^1$.  This covers the Gaussian case and the Student's $t$ examples used in the heavy-tailed discussion; in this sense it is more general than the Gaussian-noise assumption often used in SDE models \citep{ahn2012bayesian,chen2014stochastic,mandt2016variational,mandt2017stochastic,zhu2019anisotropic,wu2020noisy,Xie2021}, with intuition discussed in \citet{jastrzkebski2017three}.
Second, we assume a bounded and closed domain when it is needed to control the regularity of compression-induced covariance terms.  This is a standard assumption in distributed and compressed optimization analyses \citep{shamir2014distributed,wang2017memory,zhao2018proximal,yu2019double,aviv2021learning,ayache2023walk,marfoq2023federated,deng2024distributed}.  It is not restrictive for the role played here: the convergence of DCSGD is already known \citep{khirirat2018distributed, li2020unified}, while this appendix uses the SDE to derive scaling laws such as Proposition~\ref{dcsgd:prop:DCSGD_RecoverLaws_Main}.  Finally, for every compact set $K$ we assume
\[
    \sup_{x\in K}|g(x,\cdot)|\in L^1(\mathbb{R}^n),
\]
which is satisfied by the Gaussian model.

\paragraph{DSignSGD.}
For DSignSGD, we use the density assumptions from DCSGD together with the polynomial-growth condition on the functions $l_m(x)$ in Eq.~\eqref{app:eq:sqrt_derivative_lm}.  This condition is used to guarantee that the square roots of the sign-covariance coefficients belong to $G$ together with their derivatives.  The same condition is satisfied by the Gaussian and Student's $t$ examples considered in the analysis.

\paragraph{Remark.}
The assumptions above are sufficient technical conditions for the SDE approximation results.  In line with Remark~11 of \citet{li2019stochastic}, some global regularity assumptions can be enforced by modifying the loss outside the relevant region when gradients point inward for sufficiently large $x$.

Regarding the drift and diffusion coefficients, several works using the same weak-approximation framework do not explicitly verify all coefficient regularity conditions before applying approximation theorems \citep{hu2019global,an2020stochastic,zhu2020sharp,cui2020momentum,maulen2021continuous,wang2022two,compagnoni2023sde,compagnoni2024sde,li2017stochastic}.  The proof strategy of \citet{li2019stochastic} effectively restricts the analysis to compact sets in order to use mollification and regularity arguments.  We therefore state the assumptions explicitly and refer to the shared sign-regularity lemmas in Section~\ref{app:shared_sign_regularities} whenever they are needed.

\subsection{Distributed SGD}

This subsection provides the first formal derivation of an SDE model for DSGD. Let us consider the stochastic process $ X_t \in \mathbb{R}^{d} $ defined as the solution of

\begin{equation}\label{dcsgd:eq:DUSGD_SDE}
    d X_t = - \nabla f(X_t) dt + \sqrt{\frac{\eta}{N}} \sqrt{\hat{\Sigma}(X_t)} dW_t,
\end{equation}
where $\hat{\Sigma}(x)\eqdef  \frac{1}{N} \sum_{i=1}^{N} \Sigma_i(x)$ is the average of the covariance matrices of the $N$ clients.
\begin{mybox}{gray}
\begin{theorem}[Stochastic modified equations] \label{dcsgd:thm:DSGD_SDE}
Let $0<\eta<1, T>0$ and set $N=\lfloor T / \eta\rfloor$. Let $ x_k \in \mathbb{R}^{d}, 0 \leq k \leq N$ denote a sequence of DSGD iterations defined by Eq.~\ref{dcsgd:eq:DUSGD_Discr_Update}. Consider the stochastic process $X_t$ defined in Eq.~\ref{dcsgd:eq:DUSGD_SDE} and fix some test function $g \in G$ and suppose that $g$ and its partial derivatives up to order 6 belong to $G$.

Then, under the assumptions of Section~\ref{dcsgd:sec:AllAss}, there exists a constant $ C>0 $ independent of $ \eta $ such that for all $ k=0,1, \ldots, N $, we have

$$
\left|\E g\left(X_{k \eta}\right)-\E g\left(x_k\right)\right| \leq C \eta .
$$

That is, the SDE \eqref{dcsgd:eq:DUSGD_SDE} is an order $ 1 $ weak approximation of the DSGD iterations \eqref{dcsgd:eq:DUSGD_Discr_Update}.
\end{theorem}
\end{mybox}

\begin{proof}
First, we calculate the expected value of the increments of DSGD:
\begin{equation}
    \E \left[ x_{k+1} - x_{k}  \right] = \E\left[ - \frac{\eta}{N} \sum_{i=1}^{N} \nabla f_{\gamma_i} (x_k)  \right] = -\eta \nabla f(x_k);
\end{equation}
Then, we calculate the covariance matrix of the gradient noise of DSGD:
\begin{align}
    \tilde{\Sigma}(x_k) & = \eta^2 \E\left[ \left( \nabla f(x_k) - \frac{1}{N}\sum_{i=1}^{N} \nabla f_{\gamma_i} (x_k)  \right) \left( \nabla f(x_k) - \frac{1}{N}\sum_{j=1}^{N} \nabla f_{\gamma_j} (x_k)  \right)^{\top} \right] \\
    & = \frac{\eta^2}{N} \frac{1}{N} \sum_{i,j=1}^{N} \E \left[ \left( \nabla f(x_k) - \nabla f_{\gamma_i} (x_k)  \right) \left( \nabla f(x_k) - \nabla f_{\gamma_j} (x_k)  \right)^{\top}\right] \\
    & = \frac{\eta^2}{N} \frac{1}{N} \sum_{i=1}^{N} \E \left[ \left( \nabla f(x_k) - \nabla f_{\gamma_i} (x_k)  \right) \left( \nabla f(x_k) - \nabla f_{\gamma_i} (x_k)  \right)^{\top}\right] \\
    & =  \frac{\eta^2}{N} \frac{1}{N} \sum_{i=1}^{N} \Sigma_i(x_k),
\end{align}
where we use independence of $(\nabla f(x_k) - \nabla f_{\gamma_i}(x_k)$ for $i\in[N]$. The claim follows from Lemma~\ref{app:lem:small_noise_sde_moments} and Theorem~\ref{app:thm:milstein_moment_matching} as drift and diffusion terms are regular by assumption.
\end{proof}

\begin{theorem}\label{dcsgd:thm:DSGD_Convergence_App}
    If $f$ is $\mu$-PL, $L$-smooth, and $ \tr(\Sigma_i(x)) < \mathcal{L}_{\sigma_i}$
    \begin{equation}
        \E \left[ f(X_t) - f(X_*) \right] \leq  \left( f(X_0) - f(X_*) \right) e^{- 2\mu t}  + \frac{\eta L \overline{\mathcal{L}}_{\sigma}} {4 \mu N} (1 - e^{- 2\mu t}),
    \end{equation}
where $\overline{\mathcal{L}}_{\sigma} \eqdef \frac{1}{N} \sum_{i=1}^{N} \mathcal{L}_{\sigma_i}$.
\end{theorem}
\begin{proof}
Using Itô's Lemma
\begin{align}
    d (f(X_t) - f(X_*)) & = - \nabla f(X_t)^{\top} \nabla f(X_t) dt + \mathcal{O}(\text{Noise}) + \frac{\eta}{2 N} \tr(\nabla^2 f(X_t) \tilde{\Sigma}(X_t)) dt \\
    & \leq -2 \mu (f(X_t) - f(X_*)) dt + \frac{\eta L \overline{\mathcal{L}_\sigma}}{2 N} dt + \mathcal{O}(\text{Noise}),
\end{align}
which implies the thesis.
\end{proof}

\begin{corollary}
    Let the batch size be $ \delta B$, learning rate $\kappa \eta$, and $\alpha N$ clients. The scaling law to preserve the performance independently of $\delta$, $\kappa$, and $\alpha$ is $\frac{\kappa}{\alpha \delta} = 1$.
\end{corollary}
\begin{proof}
    It follows the same steps as Theorem~\ref{dcsgd:thm:DSGD_SDE} to derive the SDE and Theorem~\ref{dcsgd:thm:DSGD_Convergence_App} to derive the bound. Then, one needs to find the functional relationship between $\kappa$, $\alpha$, and $\delta$ such that the bound does not depend on them.
\end{proof}

\begin{theorem}
    If $f$ is $L$-smooth, we use a learning rate scheduler $\eta_t$ such that $\phi^i_t = \int_0^t (\eta_s)^i ds$, $\phi^1_t \overset{t \rightarrow \infty}{\rightarrow} \infty$, $\frac{\phi^2_t}{\phi^1_t} \overset{t \rightarrow \infty}{\rightarrow} 0$, and $\overline{\mathcal{L}}_{\sigma}\eqdef \frac{1}{N} \sum_{i=1}^{N} \mathcal{L}_{\sigma_i}$
    \begin{equation}
        \E \left[ \lVert \nabla f(X_{\tilde{t}}) \rVert_2^2\right] \leq \frac{f(X_0) - f(X_*)}{\phi^1_t}  + \frac{\eta L \overline{\mathcal{L}}_{\sigma} }{2   N} \frac{\phi^2_t}{\phi^1_t} \overset{t \rightarrow \infty}{\rightarrow} 0,
    \end{equation}
where $\tilde{t}$ has distribution $\frac{\eta_{\tilde{t}}}{\phi^1_t}$.
\end{theorem}
\begin{proof}
Using Itô's Lemma and using a learning rate scheduler $\eta_t$ during the derivation of the SDE of Theorem~\ref{dcsgd:thm:DSGD_SDE}, we have
\begin{align}
    d (f(X_t) - f(X_*)) & = - \eta_t \lVert \nabla f(X_t) \rVert_2^2 dt + \mathcal{O}(\text{Noise}) + (\eta_t)^2\frac{\eta}{2 N} \tr(\nabla^2 f(X_t) \tilde{\Sigma}(X_t)) dt \\
    & \leq - \eta_t \lVert \nabla f(X_t) \rVert_2^2 dt + \mathcal{O}(\text{Noise}) + (\eta_t)^2\frac{\eta L \overline{\mathcal{L}}_{\sigma}}{2 N} dt.
\end{align}
Let us now observe that since $\int_{0}^{t} \frac{\eta_s}{\phi^1_t} ds = 1$, the function $s \mapsto \frac{\eta_s}{\phi^1_t}$ defines a probability distribution and let $\tilde{t}$ have that distribution. Then by integrating over time and by the Law of the Unconscious Statistician, we have that
\begin{equation}
    \E \left[ \lVert \nabla f(X_{\tilde{t}}) \rVert_2^2\right] = \frac{1}{\phi^1_t} \int_0^{t}  \lVert \nabla f(X_s)\rVert_2^2 \eta_s ds,
\end{equation}
meaning that
\begin{equation}
    \E \left[ \lVert \nabla f(X_{\tilde{t}}) \rVert_2^2\right] \leq \frac{f(X_0) - f(X_*)}{\phi^1_t}  + \frac{\eta L \overline{\mathcal{L}}_{\sigma} }{2   N} \frac{\phi^2_t}{\phi^1_t} \overset{t \rightarrow \infty}{\rightarrow} 0.
\end{equation}
\end{proof}

\section{Distributed Compressed SGD with Unbiased Compression}

This subsection provides the first formal derivation of an SDE model for DCSGD. Let us consider the stochastic process $ X_t \in \mathbb{R}^{d} $ defined as the solution of

\begin{equation}\label{dcsgd:eq:DCSGD_SDE}
    d X_t = - \nabla f(X_t) dt + \sqrt{\frac{\eta}{N}} \sqrt{\Tilde{\Sigma}(X_t)} dW_t,
\end{equation}
where for $\Phi_{\xi_i,\gamma_i}(x) := \mathcal{C}_{\xi_i} \left( \nabla f_{\gamma_i} (x) \right) - \nabla f_{\gamma_i}(x)$ \small
\begin{equation}
    \Tilde{\Sigma}(x) = \frac{1}{ N} \sum_{i=1}^{ N} \left( \E_{\xi_i \gamma_i} \left[ \Phi_{\xi_i,\gamma_i}(x)\Phi_{\xi_i,\gamma_i}(x)^{\top} \right] + \Sigma_i(x) \right).
\end{equation}

Before proceeding, we ensure that the SDE admits a unique solution and that its coefficients are sufficiently regular.

\begin{lemma}
    The drift term $\nabla f$ is Lipschitz, satisfies Affine Growth, and is in $G$ together with all its derivatives.
\end{lemma}
\begin{proof}
    This is obvious as we assume all of these conditions.
\end{proof}
Regarding the diffusion term, we have that

\begin{lemma}
    The diffusion term $\Tilde{\Sigma}(x)$ satisfies Affine Growth.
\end{lemma}
\begin{proof}
    Since $\lVert \sqrt{\tilde{\Sigma}_i}(x) \rVert_2 \leq \tr(\tilde{\Sigma}_i(x))^{\frac{1}{2}} \leq (\omega \lVert \nabla f(x) \rVert_2^2 + \lVert \Sigma_i (x)\rVert_{\infty}(\omega + 1))^{\frac{1}{2}} $, the linear growth of the gradient, the boundedness of $\Sigma_i$, and that $\lVert A \rVert_{\infty} \leq \sqrt{d}\lVert A \rVert_2$ for each matrix $A$.
\end{proof}

\begin{lemma}
\label{dcsgd:CorollaryNoise_DCSGD}
Let us assume the same assumptions as Lemma~\ref{app:lem:smooth_density_regularities} and that the domain is closed and sufficiently large.\footnote{This is a common assumption in the literature \citep{shamir2014distributed,wang2017memory,zhao2018proximal,yu2019double,aviv2021learning,ayache2023walk,marfoq2023federated,deng2024distributed}.} Additionally, assume that
\[
\sup_{x \in K}\left\vert g(x,\cdot) \right\vert \in L^1(\mathbb{R}^n)
\]
for all compact sets $K$. Then the entries of $\tilde{\Sigma}$ in Eq.~\ref{dcsgd:eq:DCSGD_SDE} are in $C_b^7(\mathbb{R}^n)$.
\end{lemma}
\begin{proof}
    Since we are on a closed and sufficiently large domain, by the definition of $\tilde{\Sigma}$, dominated convergence, and from the additional assumption on $g$, it follows that $\tilde{\Sigma}$ is continuous. So Lemma~\ref{app:lem:smooth_density_regularities} entails that the entries of $\tilde{\Sigma}$ are in $C_b^7(\mathbb{R}^n)$.
\end{proof}

\begin{lemma}
    The diffusion term $\Tilde{\Sigma}(x)$ is positive definite.
\end{lemma}
\begin{proof}
    By the definition of $\Tilde{\Sigma}(x)$ and the fact that $\Sigma_i(x)$ are PD by assumption, the claim follows.
\end{proof}

\begin{corollary}
    Since $\tilde{\Sigma}$ is positive definite and its entries are in $C_b^7(\mathbb{R}^n)$, $\sqrt{\tilde{\Sigma}}$ is Lipschitz.
\end{corollary}

\begin{proof}
    The function
    \[
    \varphi: \mathbb{S} \to \mathbb{S}, \quad A \mapsto \sqrt{A}
    \]
    has Fréchet derivatives of any order on $\mathbb{S}$ \citep[, e.g.,][]{MN}. Therefore, $\tilde{\Sigma}^{1/2} \in C^7(\mathbb{R}^n)$, and since $\tilde{\Sigma} \in C_b^7(\mathbb{R}^n)$, $\tilde{\Sigma}^{1/2}$ is Lipschitz continuous \citep[Proposition~6.2]{IW}.
\end{proof}

\begin{lemma}
    Under the same assumptions as Lemma~\ref{app:lem:sqrt_derivative_bounds}, $\tilde{\Sigma}^{1/2} \in G$ together with its derivatives.
\end{lemma}
\begin{proof}
    the claim follows from the regularity of the entries and the closedness and boundedness of the domain.
\end{proof}
\begin{remark}\label{dcsgd:remark:DCSGD}
    Based on the above results, we have that under mild assumptions on the noise structures (see Section~\ref{dcsgd:sec:AllAss}) that cover and generalize the well-accepted Gaussianity, and under the well-accepted closedness and boundedness of the domain, the SDE of DCSGD admits a unique solution and its coefficients are regular enough to apply Lemma~\ref{app:lem:small_noise_sde_moments} and Theorem~\ref{app:thm:milstein_moment_matching}.
\end{remark}

\begin{mybox}{gray}
\begin{theorem}[Stochastic modified equations] \label{dcsgd:thm:DCSGD_SDE}
Let $0<\eta<1, T>0$ and set $N=\lfloor T / \eta\rfloor$. Let $ x_k \in \mathbb{R}^{d}, 0 \leq k \leq N$ denote a sequence of DCSGD iterations defined by Eq.~\ref{dcsgd:eq:DCSGD_Discr_Update}. Consider the stochastic process $X_t$ defined in Eq.~\ref{dcsgd:eq:DCSGD_SDE} and fix some test function $g \in G$ and suppose that $g$ and its partial derivatives up to order 6 belong to $G$.

Then, under the assumptions of Section~\ref{dcsgd:sec:AllAss}, there exists a constant $ C>0 $ independent of $ \eta $ such that for all $ k=0,1, \ldots, N $, we have

$$
\left|\E g\left(X_{k \eta}\right)-\E g\left(x_k\right)\right| \leq C \eta .
$$

That is, the SDE \eqref{dcsgd:eq:DCSGD_SDE} is an order $ 1 $ weak approximation of the DCSGD iterations \eqref{dcsgd:eq:DCSGD_Discr_Update}.
\end{theorem}
\end{mybox}

\begin{proof}
First, we calculate the expected value of the increments of DCSGD:
\begin{align}
    \E \left[ x_{k+1} - x_{k}  \right] &= \E\left[-\frac{\eta}{N}  \sum_{i=1}^{ N} \mathcal{C}_{\xi_i} \left( \nabla f_{\gamma_i} (x_k) \right)  \right]
    = \E\left[ -\frac{\eta}{N}  \sum_{i=1}^{ N} \nabla f_{\gamma_i} (x_k) \right]\\
    & = -\frac{\eta}{N}  \sum_{i=1}^{ N} \nabla f (x_k) =  - \eta \nabla f(x_k);
\end{align}
Then, we calculate the covariance matrix of the gradient noise of DCSGD:
\begin{align}
    \tilde{\Sigma}(x_k) & = \eta^2 \E_{\xi \gamma}\left[ \left( \nabla f(x_k) - \frac{1}{N} \sum_{i=1}^{ N} \mathcal{C}_{\xi_i} \left( \nabla f_{\gamma_i} (x_k) \right) \right)\left( \nabla f(x_k) - \frac{1}{N} \sum_{j=1}^{ N} \mathcal{C}_{\xi_j} \left( \nabla f_{\gamma_j} (x_k) \right) \right)^{\top} \right] \\
    & = \frac{\eta^2}{N} \frac{1}{N} \sum_{i,j=1}^{N} \E _{\xi_i \xi_j \gamma_i\gamma_j} \left[ \left( \nabla f(x_k) - \mathcal{C}_{\xi_i} \left( \nabla f_{\gamma_i} (x_k) \right)  \right) \left( \nabla f(x_k) - \mathcal{C}_{\xi_j} \left( \nabla f_{\gamma_j} (x_k) \right)  \right)^{\top}\right] \\
    & = \frac{\eta^2}{N} \frac{1}{N} \sum_{i=1}^{N} \E_{\xi_i \gamma_i} \left[ \left( \nabla f(x_k) - \mathcal{C}_{\xi_i} \left( \nabla f_{\gamma_i} (x_k) \right)  \right) \left( \nabla f(x_k) - \mathcal{C}_{\xi_i} \left( \nabla f_{\gamma_i} (x_k) \right)  \right)^{\top}\right] \\
    & =  \frac{\eta^2}{N} \frac{1}{ N} \sum_{i=1}^{ N} \left( \E_{\xi_i \gamma_i} \left[ \Phi_{\xi_i,\gamma_i}(x_k)\Phi_{\xi_i,\gamma_i}(x_k)^{\top} \right] + \Sigma_i(x_k) \right),
\end{align}
where $\Phi_{\xi_i,\gamma_i}(x) := \mathcal{C}_{\xi_i} \left( \nabla f_{\gamma_i} (x) \right) - \nabla f_{\gamma_i}(x)$ and we use independence of $\mathcal{C}_{\xi_i}$ and $\nabla f(x_k) - \nabla f_{\gamma_i}(x_k)$ for all $i\in[N]$. Remembering Remark~\ref{dcsgd:remark:DCSGD}, the claim follows from Lemma~\ref{app:lem:small_noise_sde_moments} and Theorem~\ref{app:thm:milstein_moment_matching}.

\end{proof}
\begin{remark}
    The expression for $\tilde{\Sigma}(x)$ is easily derived for different compressors by leveraging \citet[Proposition~21]{PD2025}.
\end{remark}
In all the following results, the reader will notice that all the drifts, diffusion terms, and noise assumptions are selected to guarantee that the SDE we derived for DCSGD is indeed a $1$ weak approximation for DCSGD.

\begin{theorem}
    If $f$ is $\mu$-PL, $L$-smooth, $\overline{\omega} = \frac{1}{N} \sum_{i=1}^{N} \omega_i$,  $ \tr(\Sigma_i(x)) < \mathcal{L}_{\sigma_i}$, $\overline{\mathcal{L}}_{\sigma} := \frac{1}{N} \sum_{i=1}^{N} \mathcal{L}_{\sigma_i}$, and $\overline{\omega \mathcal{L}_\sigma}:=\frac{1}{N} \sum_{i=1}^{N} \omega_i \mathcal{L}_{\sigma_i}$
\begin{equation}
    \E \left[ f(X_t) - f(X_*) \right] \leq (f(X_0) - f(X_*))e^{- \left( 2 \mu -  \frac{\eta L^2 \overline{\omega}}{ N}\right) t} + \left(1 -  e^{-\left( 2 \mu -  \frac{\eta L^2 \overline{\omega}}{ N}\right) t}\right) \frac{\frac{\eta L \left( \overline{\mathcal{L}}_{\sigma} + \overline{\omega \mathcal{L}_\sigma} \right)}{2 N}}{\left( 2 \mu -  \frac{\eta L^2 \overline{\omega}}{ N}\right)}.
\end{equation}
\end{theorem}
\begin{proof}
Using Itô's Lemma
\begin{align}
    d (f(X_t) - f(X_*)) & = - \nabla f(X_t)^{\top} \nabla f(X_t) dt + \mathcal{O}(\text{Noise}) + \frac{\eta}{2 N} \tr(\nabla^2 f(X_t) \tilde{\Sigma}(X_t)) dt \\
    & \leq -2 \mu (f(X_t) - f(X_*)) dt \\
    &+ \frac{\eta L}{2 N} \left(\frac{1}{N} \sum_{i=1}^N  \E_{\xi_i,\gamma_i} \lVert \left(  \mathcal{C}_{\xi_i} \left( \nabla f_{\gamma_i} (x) \right) - \nabla f(x) \right) \rVert_2^2\right) dt
    + \mathcal{O}(\text{Noise}).
\end{align}
Let us focus on a single element of the summation:
\begin{align}
    &\E_{\xi_i,\gamma_i} \lVert \left(  \mathcal{C}_{\xi_i} \left( \nabla f_{\gamma_i} (x) \right) - \nabla f(x) \right) \rVert_2^2
    \quad = \E_{\gamma_i}\left[\E_{\xi_i}\left[\|\mathcal{C}_{\xi_i}(\nabla f_{\gamma_i}(x)) - \nabla f_{\gamma_i}(x)\|^2 
    + \|\nabla f_{\gamma_i}(x) - \nabla f(x)\|^2\right] \mid \gamma_i\right]\\
    & \leq  \omega_i\E_{\gamma_i} \lVert \nabla f_{\gamma_i}(x) \rVert_2^2 
    +  \E_{\gamma_i}\left[\|\nabla f_{\gamma_i}(x) - \nabla f(x)\|^2\right]  = \omega_i \lVert \nabla f(x) \rVert_2^2
    +  (\omega_i+1)\E_{\gamma_i}\left[\|\nabla f_{\gamma_i}(x) - \nabla f(x)\|^2\right]\\
    & \leq  2\omega_i L (f(x) - f(x_*)) 
    + \mathcal{L}_{\sigma_i}(\omega_i+1).
\end{align}

Therefore, we have that
    \begin{align}
        d (f(X_t) - f(X_*)) & \leq - 2 \mu (f(X_t) - f(X_*)) dt + \mathcal{O}(\text{Noise}) +  \frac{\eta L^2 \overline{\omega}}{N}(f(X_t) - f(X_*)) dt\\
        & +  \frac{\eta L \left( \overline{\mathcal{L}}_{\sigma} + \overline{\omega \mathcal{L}_\sigma} \right)}{2 N} dt,
    \end{align}
which implies the thesis.
\end{proof}
\textbf{Remark:} We observe that $\overline{\omega\mathcal{L}_{\sigma}}$ gives a tighter bound than $\overline{\omega}\mathcal{L}_{\sigma,\max}$ or $\omega_{\max}\overline{\mathcal{L}}_{\sigma}$.

\begin{theorem}
    If $f$ is $L$-smooth, we use a learning rate scheduler $\eta_t$ such that $\phi^i_t = \int_0^t (\eta_s)^i ds$, $\phi^1_t \overset{t \rightarrow \infty}{\rightarrow} \infty$, $\frac{\phi^2_t}{\phi^1_t} \overset{t \rightarrow \infty}{\rightarrow} 0$, and $\eta_t > \frac{\eta L \overline{\omega}}{2 N} (\eta_t)^2$, then,
\begin{equation}
   \E \left[\lVert \nabla f(X_{\Tilde{t}}) \rVert_2^2 \right] \leq \frac{1}{ 1  - \frac{ \eta L \overline{\omega}}{2 N} \frac{\phi^2_t}{\phi^1_t} } \left( \frac{f(X_*) - f(X_0)}{\phi^1_t}  + \frac{\phi^2_t}{\phi^1_t} \frac{\eta L}{2 N} \left( \overline{\mathcal{L}}_{\sigma} +  \overline{\omega \mathcal{L}_{\sigma} } \right) \right) \overset{t \rightarrow \infty}{\rightarrow} 0,
\end{equation}
where $\Tilde{t}$, is a random time with distribution $\frac{\eta_{\Tilde{t}} - \frac{\eta L \overline{\omega}}{2 N} (\eta_{\Tilde{t}})^2}{\phi^1_t - \frac{\eta L \overline{\omega}}{2 N} \phi^2_t}$.
\end{theorem}
\begin{proof}
Leveraging what we have shown above, we have that

\begin{align}
    d (f(X_t) - f(X_*)) & = - \eta_t \lVert \nabla f(X_t) \rVert_2^2 dt + \mathcal{O}(\text{Noise})\\
    &+ (\eta_t)^2\frac{\eta L}{2 N} \left(\frac{1}{N} \sum_{i=1}^N  \E_{\xi_i,\gamma_i} \lVert \left(  \mathcal{C}_{\xi_i} \left( \nabla f_{\gamma_i} (x) \right) - \nabla f(x) \right) \rVert_2^2\right) dt.
\end{align}
As before, $\E_{\xi_i,\gamma_i} \lVert \left(  \mathcal{C}_{\xi_i} \left( \nabla f_{\gamma_i} (x) \right) - \nabla f(x) \right) \rVert_2^2 \leq  \omega_i \lVert \nabla f(x) \rVert_2^2 + \mathcal{L}_{\sigma_i}(\omega_i+1)$. Therefore, we have that
\begin{equation}
    \E \left[ \lVert \nabla f(X_t) \rVert_2^2\right] \left( \eta_t - \frac{\eta L \overline{\omega}}{2 N} (\eta_t)^2 \right)dt \leq - d (f(X_t) - f(X_*)) + \frac{\eta L (\eta_t)^2}{2 N} \left( \overline{\mathcal{L}}_{\sigma} +  \overline{\omega \mathcal{L}_{\sigma} } \right)dt.
\end{equation}
Let us now observe that since $\int_{0}^{t} \frac{\eta_s - \frac{ \eta L \overline{\omega}}{2 N} \eta_s^2}{\phi^1_t - \frac{ \eta L \overline{\omega}}{2 N} \phi^2_t} ds = 1$, the function $s \mapsto \frac{\eta_s - \frac{ \eta L \overline{\omega}}{2 N} \eta_s^2}{\phi^1_t - \frac{ \eta L \overline{\omega}}{2 N} \phi^2_t}$ defines a probability distribution and let $\tilde{t}$ have that distribution. Then by integrating over time and by the Law of the Unconscious Statistician, we have that
\begin{equation}
    \E \left[ \lVert \nabla f(X_{\tilde{t}}) \rVert_2^2\right] = \frac{1}{\phi^1_t - \frac{ \eta L \overline{\omega}}{2 N} \phi^2_t} \int_0^{t}  \lVert \nabla f(X_s)\rVert_2^2 \left(\eta_s - \frac{ \eta L \overline{\omega}}{2 N} \eta_s^2 \right) ds,
\end{equation}
meaning that
\begin{equation}
   \E \left[\lVert \nabla f(X_{\Tilde{t}}) \rVert_2^2 \right] \leq \frac{1}{ \phi^1_t - \frac{ \eta L \overline{\omega}}{2 N} \phi^2_t } \left( f(X_*) - f(X_0)  + \phi^2_t \frac{\eta L}{2 N} \left( \overline{\mathcal{L}}_{\sigma} +  \overline{\omega \mathcal{L}_{\sigma} } \right) \right) \overset{t \rightarrow \infty}{\rightarrow} 0,
\end{equation}
where $\Tilde{t}$, is a random time with distribution $\frac{\eta_{\Tilde{t}} - \frac{\eta L \overline{\omega}}{2 N} (\eta_{\Tilde{t}})^2}{\phi^1_t - \frac{\eta L \overline{\omega}}{2 N} \phi^2_t}$.
\end{proof}

\subsection{Scaling Laws: Recovering DSGD}

\begin{proposition}\label{dcsgd:prop:DCSGD_RecoverLaws}
    Let the batch size be $ \delta B$, learning rate $\kappa \eta$, the compression rates $\beta \omega_i$, and $\alpha N$ clients. The scaling laws to recover the performance of DSGD are complex and many. For practicality and interpretability purposes, we list here those involving only two hyperparameters at the time:

\begin{enumerate}
    \item If $\kappa=\delta=1$, one needs to ensure that the relation between $\alpha$ and $\beta$ is
    \begin{equation}
        \alpha = 1 + \beta \left(\frac{\overline{\omega \mathcal{L}_\sigma}}{\overline{\mathcal{L}_\sigma}} + \frac{\overline{\omega}\overline{\mathcal{L}_\sigma}\eta L^2}{2 \mu N}\right).
    \end{equation}
    This gives rise to a trade-off between clients and compression: If there is compression, then one needs to increase the number of clients, and the stronger the compression, the more is needed. In the absence of compression, no additional clients are needed.
    \item If $\beta=\delta=1$, one needs to ensure that the relation between $\alpha$ and $\kappa$ is
    \begin{equation}
        \frac{\alpha}{\kappa} = 1 + \frac{\overline{\omega \mathcal{L}_\sigma}}{\overline{\mathcal{L}_\sigma}} + \frac{\overline{\omega}\overline{\mathcal{L}_\sigma}\eta L^2}{2 \mu N}.
    \end{equation}
    This gives rise to a trade-off between clients and learning rate: If there is compression, one can increase the learning rate, i.e., $\kappa>1$, and compensate with more clients $\alpha>\kappa>1$. If no compression is in place, the classic trade-off of DSGD $\alpha=\kappa$ is recovered.
    \item If $\beta=\kappa=1$, one needs to ensure that the relation between $\alpha$ and $\gamma$ is
    \begin{equation}
        \alpha = \frac{1 + \frac{\overline{\omega \mathcal{L}_\sigma}}{\overline{\mathcal{L}_\sigma}}}{\delta}  + \frac{\overline{\omega}\eta L^2}{2 \mu N}.
    \end{equation}
    This gives rise to a trade-off between clients and batch size: If there is compression, one can increase the batch size, i.e., $\delta \geq 1$, and needs fewer clients. If no compression is in place, the classic trade-off of DSGD $\alpha \delta=1$ is recovered.
    \item If $\alpha=\delta=1$, one needs to ensure that the relation between $\beta$ and $\kappa$ is
    \begin{equation}
        \kappa = \frac{\overline{\mathcal{L}_\sigma}}{\overline{\mathcal{L}_\sigma} + \beta \left( \overline{\omega \mathcal{L}_\sigma} + \frac{\overline{\omega}\eta L^2}{2 \mu N}\right)} .
    \end{equation}
    This gives rise to a trade-off between learning rate and compression: More compression, requires a lower learning rate. No compression implies no change in the learning rate.
    \item If $\alpha=\kappa=1$, one needs to ensure that the relation between $\beta$ and $\delta$ is
    \begin{equation}
        \delta = \frac{2 \mu \left(\overline{\mathcal{L}_\sigma} + \beta \overline{\omega \mathcal{L}_\sigma} \right)}{\overline{\mathcal{L}_\sigma} \left(2\mu - \beta \frac{\overline{\omega}\eta L^2}{ N} \right)} .
    \end{equation}
    This gives rise to a trade-off between batch size and compression: More compression, requires a larger batch size. No compression implies no change in batch size.
    \item If $\alpha=\beta=1$, one needs to ensure that the relation between $\kappa$ and $\delta$ is
    \begin{equation}
        \kappa = \frac{\delta \overline{\mathcal{L}_\sigma}}{\overline{\mathcal{L}_\sigma} +  \overline{\omega \mathcal{L}_\sigma} + \delta \frac{\overline{\omega}\eta L^2}{2 \mu N} } .
    \end{equation}
    This gives rise to a trade-off between learning rate and batch size: More batch size requires a larger learning rate. No compression implies the classic $\kappa=\delta$ of DSGD.
\end{enumerate}
We summarize the derived rules in the following table:
\begin{table}[ht]
    \centering
    \begin{tabular}{|c|c|}
        \hline
        \textbf{Scaling Law} & \textbf{Implication}\\
        \hline
        $\alpha = 1 + \beta \frac{\overline{\omega \mathcal{L}_\sigma}}{\overline{\mathcal{L}_\sigma}} + \beta \frac{\overline{\omega}\overline{\mathcal{L}_\sigma}\eta L^2}{2 \mu N}$ & CR $\uparrow \implies$ clients $\uparrow$\\
        \hline
        $\frac{\alpha}{\kappa} = 1 + \frac{\overline{\omega \mathcal{L}_\sigma}}{\overline{\mathcal{L}_\sigma}} + \frac{\overline{\omega}\overline{\mathcal{L}_\sigma}\eta L^2}{2 \mu N}$ & LR $\uparrow \implies$ clients $\uparrow$\\
        \hline
        $\alpha = \frac{1}{\delta} \left(1 + \frac{\overline{\omega \mathcal{L}_\sigma}}{\overline{\mathcal{L}_\sigma}}\right) + \frac{\overline{\omega}\eta L^2}{2 \mu N}$ & BS $\downarrow \implies$ clients $\uparrow$\\
        \hline
        $\kappa = \frac{\overline{\mathcal{L}_\sigma}}{\overline{\mathcal{L}_\sigma} + \beta \left( \overline{\omega \mathcal{L}_\sigma} + \frac{\overline{\omega}\eta L^2}{2 \mu N}\right)}$ & CR $\uparrow \implies$ LR $\downarrow$\\
        \hline
        $\delta = \frac{2 \mu \left(\overline{\mathcal{L}_\sigma} + \beta \overline{\omega \mathcal{L}_\sigma} \right)}{\overline{\mathcal{L}_\sigma} \left(2\mu - \beta \frac{\overline{\omega}\eta L^2}{ N} \right)}$ & CR $\uparrow \implies$ BS $\uparrow$\\
        \hline
        $\kappa = \frac{\delta \overline{\mathcal{L}_\sigma}}{\overline{\mathcal{L}_\sigma} +  \overline{\omega \mathcal{L}_\sigma} + \delta \frac{\overline{\omega}\eta L^2}{2 \mu N} }$ & BS $\uparrow \implies$ LR $\uparrow$\\
        \hline
    \end{tabular}
    \caption{Summary of Trade-Offs Between Parameters (CR = Compression Rate, LR = Learning Rate, and BS = Batch Size).}
    \label{dcsgd:table:DCSGD_Laws}
\end{table}
Of course, in the absence of compression, all scaling laws reduce to the scaling laws of DSGD.
\end{proposition}

\begin{proof}
    Using Itô's Lemma on $f$, we have that
    \begin{align}
        d (f(X_t) - f(X_*)) & = -\kappa \lVert \nabla f(X_t) \rVert_2^2 dt + \mathcal{O}(\text{Noise}) + \frac{\eta \kappa^2 }{2 \alpha N} \tr(\nabla^2 f(X_t) \Tilde{\Sigma}(X_t)) dt \\
        \leq & - 2 \mu \kappa (f(X_t) - f(X_*)) dt + \mathcal{O}(\text{Noise})\\
        & \;+\;  \frac{\eta \kappa^2 L}{2 \alpha N}   \frac{1}{\alpha N} \sum_{i=1}^{\alpha N} \E_{\xi_i,\gamma_i} \lVert \left(  \mathcal{C}_{\xi_i} \left( \nabla f_{\gamma_i} (x) \right) - \nabla f(x) \right) \rVert_2^2 dt.
    \end{align}

As above, $\E_{\xi_i,\gamma_i} \lVert \left(  \mathcal{C}_{\xi_i} \left( \nabla f_{\gamma_i} (x) \right) - \nabla f(x) \right) \rVert_2^2 \leq  2\beta\omega_i L (f(x) - f(x_*))  + \frac{\mathcal{L}_{\sigma_i}}{\delta B}(\beta \omega_i+1) $. Therefore, we have that
    \begin{align}
        d (f(X_t) - f(X_*)) & \\
        \leq & - 2 \mu \kappa (f(X_t) - f(X_*)) dt + \mathcal{O}(\text{Noise}) 
        +  \frac{ \eta \kappa^2 L^2 \overline{\omega} \beta}{ \alpha N}(f(X_t) - f(X_*)) dt\\
        + &  \frac{\eta \kappa^2 L \overline{\mathcal{L}}_{\sigma}}{2 B \delta \alpha N} dt + \frac{\beta \eta \kappa^2 L \overline{\omega \mathcal{L}_\sigma}}{2 B \delta \alpha N} dt,
    \end{align}
which implies that
\begin{align}
    \E \left[ f(X_t) - f(X_*) \right] &\leq (f(X_0) - f(X_*))e^{- \left( 2 \mu -  \frac{ \eta \kappa L^2 \overline{\omega} \beta}{ \alpha N}\right) \kappa t} \\
    & \qquad + \left(1 -  e^{-\kappa \left( 2 \mu -  \frac{\eta \kappa L^2 \overline{\omega}}{ \alpha N}\right) t}\right) \frac{\frac{\eta \kappa L \overline{\mathcal{L}}_{\sigma}}{2 B \delta \alpha N} + \frac{\beta \eta \kappa L \overline{\omega \mathcal{L}_\sigma}}{2 B \delta \alpha N}}{\left( 2 \mu -  \frac{\eta \kappa L^2 \overline{\omega}\beta}{ \alpha N}\right)}.
\end{align}

Now, we need to find functional relationships between $\alpha$, $\delta$, $\kappa$, and $\beta$ such that the asymptotic value of the loss of DCSGD with hyperparameters $(\kappa \eta, \delta B, \beta \omega_i, \alpha N)$ matches the asymptotic loss value of DSGD with hyperparameters $(\eta, B, N)$:
\begin{equation}
     \frac{\frac{\eta \kappa L \overline{\mathcal{L}}_{\sigma}}{2 B \delta \alpha N} + \frac{\beta \eta \kappa L \overline{\omega \mathcal{L}_\sigma}}{2 B \delta \alpha N}}{\left( 2 \mu -  \frac{\eta \kappa L^2 \overline{\omega}\beta}{ \alpha N}\right)} = \frac{\eta L \overline{\mathcal{L}}_{\sigma}} {4 \mu N B}.
\end{equation}
Since a general formula involving all four quantities is difficult to interpret, we derive six rules: For each of them, we keep two scaling parameters constant to $1$ and study the relationship between the remaining two.

Let us prove one to show the mechanism as they are all derived in a few passages. We focus on the first one, for which we set $\kappa=\delta=1$ and study the relationship between $\alpha$ and $\beta$. To do this, we solve

\begin{align}
     & \frac{\frac{\eta L \overline{\mathcal{L}}_{\sigma}}{2 B \alpha N} + \frac{\beta \eta L \overline{\omega \mathcal{L}_\sigma}}{2 B \alpha N}}{\left( 2 \mu -  \frac{\eta L^2 \overline{\omega}\beta}{ \alpha N}\right)} = \frac{\eta L \overline{\mathcal{L}}_{\sigma}} {4 \mu N B} \implies \frac{\frac{ \overline{\mathcal{L}}_{\sigma} + \beta  \overline{\omega \mathcal{L}_\sigma} }{ \alpha } }{\left( 2 \mu -  \frac{\eta L^2 \overline{\omega}\beta}{ \alpha N}\right)} = \frac{\overline{\mathcal{L}}_{\sigma}} {2\mu } \\
     \implies & \frac{1}{\alpha}  2 \mu \left( \overline{\mathcal{L}}_{\sigma} + \beta  \overline{\omega \mathcal{L}_\sigma} \right) = \overline{\mathcal{L}}_{\sigma} \left( 2 \mu -  \frac{1}{\alpha}\frac{\eta L^2 \overline{\omega}\beta}{ N} \right),
\end{align}
which implies the thesis. All the other rules are derived similarly.
\end{proof}

\subsection{Stationary Distribution}

Let us focus on a quadratic function $f(x) = \frac{x^{\top} H x}{2}$ such that $H = \diag(\lambda_1, \cdots, \lambda_d)$ where each $\lambda_j >0$.
\begin{proposition}\label{dcsgd:prop:DCSGD_StaDistr_App}
     Let us consider the $k$-Sparsification compressor. Then,
     \begin{equation}
    \E[X_t] = e^{-H t} X_0 \rightarrow 0,
\end{equation}
and, for $M:= 2 H\left(I_d-\frac{\eta H}{2 N}\left( \frac{d}{k} - 1\right)\right)$,
\begin{equation}
    Cov  \left[ X_t \right] = e^{-M t} X_0^2 + \frac{\eta}{N}\frac{d}{k} \overline{\sigma^2} M^{-1} (I_d - e^{-M t}) - e^{-2H t} X_0^2 \rightarrow \frac{\eta}{N} \frac{d}{k} \overline{\sigma^2} M^{-1}.
\end{equation}
\end{proposition}

\begin{proof}

It is clear that
\begin{equation}
    d \E[X_t] = - H \E[X_t] dt,
\end{equation}
which implies that
\begin{equation}
    \E[X_t] = e^{-H t} X_0 \rightarrow 0.
\end{equation}

Let us now focus on the dynamics of the square of the $j$-th coordinate $(X_t)_j$ of $X_t$ which, for ease of notation, we call $Z_t$. Since we need to apply Itô's Lemma on $((X_t)_j)^2$, we need to observe that since this is the square of $j$-th component of $X_t$, it can be rewritten as the square of the projection of $X_t$ on the $j$-th coordinate as $\pi_j(X_t)$. Therefore, we have that by Itô's Lemma:

\begin{align}
        d((\pi_j(X_t))^2) & = \partial_t ((\pi_j(X_t))^2) dt + \langle \nabla ((\pi_j(X_t))^2), \nabla f(X_t) \rangle dt \\
        & +  \frac{1}{2}\tr\left(\frac{\eta}{N} \Tilde{\Sigma}(X_t) \nabla^2 ((\pi_j(X_t))^2) \right)dt 
        + \langle\nabla (\pi_j(X_t))^2,\sigma_t\rangle dW_t \\
        & = - (H X_t)^{\top}  \nabla ((\pi_j(X_t))^2) dt + \mathcal{O}(\text{Noise}) + \frac{\eta}{2 N} \tr \left( \nabla^2 ((\pi_j(X_t))^2) \Tilde{\Sigma}(X_t) \right) dt.
\end{align}
Since $\nabla ((\pi_j(X_t))^2) = \left(0, \cdots, 0, 2 (X_t)_j, 0, \cdots, 0\right)$ and $ \nabla^2 ((\pi_j(X_t))^2) = \diag\left(0, \cdots, 0, 2 , 0, \cdots, 0\right)$, we have that
\begin{align}
    d\left(\left((X_t)_j\right)^2\right) &= d \left((\pi_j(X_t))^2\right) = - (H X_t)^{\top}  \nabla ((\pi_j(X_t))^2)  dt + \mathcal{O}(\text{Noise})\\
    & + \frac{\eta}{2 N} \tr \left( \nabla^2 ((\pi_j(X_t))^2) \Tilde{\Sigma}(X_t) \right) dt,
\end{align}
meaning that
\begin{equation}
    d (Z_t^2) = - 2 h_j Z_t^2 dt + \mathcal{O}(\text{Noise}) + \frac{ \eta}{N} \Tilde{\Sigma}_{jj}(X_t) dt.
\end{equation}
Since we have that
\begin{align}
    \Tilde{\Sigma}(x) & = \frac{1}{N} \sum_{i=1}^{N} \E_{\xi_i \gamma_i} \left[ \left(  \mathcal{C}_{\xi_i} \left( \nabla f_{\gamma_i} (x) \right) - \nabla f(x) \right)\left(  \mathcal{C}_{\xi_i} \left( \nabla f_{\gamma_i} (x) \right) - \nabla f(x) \right)^{\top} \right] \\
    & = \frac{1}{N} \sum_{i=1}^{N} \E_{\xi_i \gamma_i} \left[  \mathcal{C}_{\xi_i} \left( \nabla f_{\gamma_i} (x) \right)\mathcal{C}_{\xi_i} \left( \nabla f_{\gamma_i} (x) \right)^{\top}\right] - \nabla f(x)\nabla f(x)^{\top}  \\
    & = \frac{1}{N} \sum_{i=1}^{N} \left( \frac{d}{k} \nabla f(x)\nabla f(x)^{\top} + \frac{d}{k} (\Sigma_i(X_t)) \right) - \nabla f(x)\nabla f(x)^{\top} \\
    & = \left( \frac{d}{k} - 1  \right)\nabla f(x)\nabla f(x)^{\top} + \frac{d}{k} \overline{\Sigma^2},
\end{align}
where $\overline{\Sigma^2}:= \frac{1}{N} \sum_{i=1}^{N} (\Sigma_i(X_t))$. Therefore, we have that
\begin{equation}
    \E\left[ (X_t)^2 \right] = e^{-M t} X_0^2 + \frac{\eta}{N} \frac{d}{k} \overline{\sigma^2} M^{-1} (I_d - e^{-M t})
\end{equation}
where $\overline{\sigma^2}:= \diag(\overline{\Sigma^2})$. The claim follows from here.
\end{proof}

\section{Distributed SignSGD}

This subsection provides the first formal derivation of an SDE model for DSignSGD. Note that the single node case was simultaneously tackled by \citet{compagnoni2025adaptive} and \citet{xiao2025exact}: The first derived the SDE for SignSGD under the WA framework, while \citet{xiao2025exact} derived an SDE for SignSGD in the high-dimensional setting for a linear regression task --- See Appendix F in \citet{xiao2025exact} for a comparison between the two derivations. Let us consider the stochastic process $ X_t \in \mathbb{R}^{d} $ defined as the solution of

\begin{equation}\label{dcsgd:eq:DSignSGD_SDE}
   d X_t = - \frac{1}{N} \sum_{i=1}^{N} \left( 1 - 2 \mathbb{P}(\nabla f_{\gamma_i} (X_t) <0) \right) dt + \sqrt{\frac{\eta}{N}}\sqrt{\overline{\Sigma}(X_t)} dW_t.
\end{equation}
where
\begin{equation}\label{dcsgd:eq:DSignSGD_CovMatr}
    \overline{\Sigma}(X_t) := \frac{1}{N} \sum_{i=1}^{N} \overline{\Sigma_i}(X_t),
\end{equation}
and  $ \overline{\Sigma_i}(x) = \E[\xi_{\gamma_i}(x)\xi_{\gamma_i}(x)^\top]$ where $\xi_{\gamma_i}(x):= \sign (\nabla f_{\gamma_i}(x)) - 1 + 2 \mathbb{P}(\nabla f_{\gamma_i}(x)<0)$ the noise in the sample $ \sign \left(\nabla f_{\gamma_i}(x) \right)$.

Before proceeding, we ensure that the SDE admits a unique solution and that its coefficients are sufficiently regular.

\begin{lemma}
    The drift term $b(x):= \frac{1}{N} \sum_{i=1}^{N} \left( 1 - 2 \mathbb{P}(\nabla f_{\gamma_i}(x) < 0) \right)$ is Lipschitz, satisfies affine growth, and belongs to the space $G$ together with its derivatives.
\end{lemma}

\begin{proof}
    Since we are assuming that the gradient noise has a smooth and bounded probability density function,\footnote{This is commonly assumed in the literature. Among others, \citet{ahn2012bayesian,chen2014stochastic,mandt2016variational,mandt2017stochastic,zhu2019anisotropic,wu2020noisy,Xie2021} assume that it is Gaussian, while \citet{jastrzkebski2017three} offers an intuitive justification.} the drift can be rewritten in terms of the CDF $F_{Z_i}(x)$ of the noise as the average of $b_i(x):= 1 - 2 F_{Z_i}(-\nabla f(x))$, whose derivative is $2 F^{'}_{Z_i}(-\nabla f(x))\nabla^2 f(x)$. Since the density functions and the Hessian of $f$ are bounded, we conclude that the derivative is bounded. Therefore, the drift is Lipschitz and as regular as $\nabla f$, meaning that each entry is in $G$, together with its derivatives. Finally, since it is bounded, it has affine growth.
\end{proof}

\begin{lemma}
    The diffusion coefficient $\sqrt{\overline{\Sigma}}$ satisfies the affine growth condition.
\end{lemma}

\begin{proof}
    Since it is bounded, the result follows immediately.
\end{proof}

\begin{lemma}
\label{dcsgd:CorollaryNoise}
Let us assume the same assumptions as Lemma~\ref{app:lem:smooth_density_regularities}. Additionally, assume that
\[
\sup_{x \in K}\left\vert g(x,\cdot) \right\vert \in L^1(\mathbb{R}^n)
\]
for all compact sets $K$. Then the entries of $\overline{\Sigma}$ in Eq.~\ref{dcsgd:eq:DSignSGD_CovMatr} are in $C_b^7(\mathbb{R}^n)$.
\end{lemma}

\begin{proof}
    By the definition of $\overline{\Sigma}$ in terms of the $\text{sign}$-function and dominated convergence, from the additional assumption on $g$, it follows that $\overline{\Sigma}$ is continuous. So Lemma~\ref{app:lem:smooth_density_regularities} entails that the entries of $\overline{\Sigma}$ are in $C_b^7(\mathbb{R}^n)$.
\end{proof}

\begin{lemma}
    Under the assumption that
    \begin{equation}\label{dcsgd:PositiveDensity}
    g(x,y) > 0,
    \end{equation}
    the covariance matrix $\overline{\Sigma}$ is positive definite.
\end{lemma}

\begin{proof}
    Let us focus on the case $N=1$ as the generalization is straightforward. For $y = (y_1, \dots, y_n)^T$, observe that
    \[
    \left( \overline{\Sigma}(x) y, y \right) = \sum_{i,j=1}^{n} y_i \mathbb{E} \left[ \xi_{\gamma}^i(x) \xi_{\gamma}^j(x) \right] y_j = \mathbb{E} \left[ \left( \sum_{i=1}^{n} \xi_{\gamma}^i(x) y_i \right)^2 \right].
    \]
    Using the definition of $\xi_{\gamma}$ and the positivity of the density $g$, we can argue by contradiction and see that for $y \neq 0$, the right-hand side of the equation must be strictly greater than zero for all $x$. Therefore, $\overline{\Sigma}(x) \in \mathbb{S}$ for all $x$, where $\mathbb{S}$ denotes the open set of positive definite matrices in the space of symmetric $n \times n$ matrices.
\end{proof}

\begin{corollary}
    Since $\overline{\Sigma}$ is positive definite and its entries are in $C_b^7(\mathbb{R}^n)$, $\sqrt{\overline{\Sigma}}$ is Lipschitz.
\end{corollary}

\begin{proof}
    The function
    \[
    \varphi: \mathbb{S} \to \mathbb{S}, \quad A \mapsto \sqrt{A}
    \]
    has Fréchet derivatives of any order on $\mathbb{S}$ \citep[e.g.][]{MN}. Therefore, $\overline{\Sigma}^{1/2} \in C^7(\mathbb{R}^n)$, and since $\overline{\Sigma} \in C_b^7(\mathbb{R}^n)$, $\overline{\Sigma}^{1/2}$ is Lipschitz continuous \citep[Proposition~6.2]{IW}.
\end{proof}

\begin{proposition}
\label{dcsgd:Prop}
Assume the conditions of Lemma~\ref{app:lem:sqrt_derivative_bounds} and assume that the functions $l_m(x)$ for $m=1, \dots, 7$ in Eq.~\eqref{app:eq:sqrt_derivative_lm} are of polynomial growth. Then $\overline{\Sigma}^{1/2} \in G$ together with its derivatives.
\end{proposition}

\begin{corollary}
    If the noise $Z(x) \sim \mathcal{N}(0,\Sigma)$ or $Z(x) \sim t_{\nu}(0,\Sigma)$, then $\overline{\Sigma}^{1/2} \in G$ together with its derivatives.
\end{corollary}
\begin{proof}
With the definition of $\Xi_{\nu}(x)$ given in Corollary~\ref{dcsgd:thm:DSignSGD_Theorem_Student_App}, the function $K(x) := \sqrt{1- 4\Xi_{\nu}(x)^2}$ is in $G$ together with its derivative: It is easy to verify that all the derivatives of $K(x)$ are bounded even in the case $\nu=1$, which is the most pathological one. Therefore, in the case $N=1$, $\sqrt{\overline{\Sigma}}(x)$ is in $G$ together with its derivatives. Generalizing to $N>1$ follows the same steps.
   
\end{proof}

\begin{remark}\label{dcsgd:remark:DsignSGD}
    Based on the above results, we have that under mild assumptions on the noise structures (see Section~\ref{dcsgd:sec:AllAss}) that cover and generalize the well-accepted Gaussianity, e.g., covering Student's t as well, the SDE of DSignSGD admits a unique solution and its coefficients are regular enough to apply Lemma~\ref{app:lem:small_noise_sde_moments} and Theorem~\ref{app:thm:milstein_moment_matching}.
\end{remark}

\begin{mybox}{gray}
\begin{theorem}[Stochastic modified equations] \label{dcsgd:thm:DSignSGD_SDE}
Let $0<\eta<1, T>0$ and set $N=\lfloor T / \eta\rfloor$. Let $ x_k \in \mathbb{R}^{d}, 0 \leq k \leq N$ denote a sequence of DSignSGD iterations defined by Eq.~\ref{dcsgd:eq:DSignSGD_Discr_Update}. Consider the stochastic process $X_t$ defined in Eq.~\ref{dcsgd:eq:DSignSGD_SDE} and fix some test function $g \in G$ and suppose that $g$ and its partial derivatives up to order 6 belong to $G$.

Then, under the assumptions of Section~\ref{dcsgd:sec:AllAss}, there exists a constant $ C>0 $ independent of $ \eta $ such that for all $ k=0,1, \ldots, N $, we have

$$
\left|\E g\left(X_{k \eta}\right)-\E g\left(x_k\right)\right| \leq C \eta .
$$

That is, the SDE \eqref{dcsgd:eq:DSignSGD_SDE} is an order $ 1 $ weak approximation of the DSignSGD iterations \eqref{dcsgd:eq:DSignSGD_Discr_Update}.
\end{theorem}
\end{mybox}

\begin{proof}
First, we calculate the expected value of the increments of DSignSGD:
\begin{equation}
    \E \left[ x_{k+1} - x_{k}  \right] = \E\left[-\frac{\eta}{N}  \sum_{i=1}^{ N} \sign(\nabla f_{\gamma_i}(x_k))  \right] = - \frac{\eta}{N}  \sum_{i=1}^{ N} \left(1  - 2 \mathbb{P}(\nabla f_{\gamma_i}(x_k)<0) \right);
\end{equation}
Then, we calculate the covariance matrix of the gradient noise of DSignSGD:
\begin{align}
    \overline{\Sigma}(x_k) & = \eta^2 \E_{\gamma}\left[ \left( \frac{1}{N}  \sum_{i=1}^{ N} \sign(\nabla f_{\gamma_i}(x_k) -\frac{1}{N}  \sum_{i=1}^{ N} \left(1  - 2 \mathbb{P}(\nabla f_{\gamma_i}(x_k)<0) \right) \right)\right.\\
    &\qquad \qquad \left.\left( \frac{1}{N}  \sum_{i=1}^{ N} \sign(\nabla f_{\gamma_i}(x_k) -\frac{1}{N}  \sum_{i=1}^{ N} \left(1  - 2 \mathbb{P}(\nabla f_{\gamma_i}(x_k)<0) \right) \right)^{\top} \right] \\
    & = \frac{\eta^2}{N} \frac{1}{N} \sum_{i,j=1}^{N} \E _{\gamma_i\gamma_j} \left[ \left( \sign(\nabla f_{\gamma_i}(x_k)) - 1 + 2 \mathbb{P}(\nabla f_{\gamma_i}(x_k)<0)  \right) \right.\\
    &\qquad \qquad \left.\left( \sign(\nabla f_{\gamma_j}(x_k)) - 1 + 2 \mathbb{P}(\nabla f_{\gamma_j}(x_k)<0)  \right)^{\top}\right] \\
    & = \frac{\eta^2}{N} \frac{1}{N} \sum_{i=1}^{N} \E_{ \gamma_i} \left[ \left( \sign(\nabla f_{\gamma_i}(x_k)) - 1 + 2 \mathbb{P}(\nabla f_{\gamma_i}(x_k)<0)  \right)\right.\\
    &\qquad \qquad \left.\left( \sign(\nabla f_{\gamma_i}(x_k)) - 1 + 2 \mathbb{P}(\nabla f_{\gamma_i}(x_k)<0)  \right)^{\top}\right] \\
    & =  \frac{\eta^2}{N} \frac{1}{N} \sum_{i=1}^{N} \overline{\Sigma}_i(x_k).
\end{align}
where we use independence of $\gamma_i$ for all $i\in[N]$. Remembering Remark~\ref{dcsgd:remark:DsignSGD}, the claim follows from Lemma~\ref{app:lem:small_noise_sde_moments} and Theorem~\ref{app:thm:milstein_moment_matching}.
\end{proof}
In all the following results, the reader will notice that all the drifts, diffusion terms, and noise assumptions are selected to guarantee that the SDE we derived for DSignSGD is indeed a $1$ weak approximation for DSignSGD.
\begin{corollary}\label{dcsgd:thm:DSignSGD_Theorem_Student_App}
Let us take the same assumptions as Theorem~\ref{dcsgd:thm:DSignSGD_SDE}, and that the stochastic gradients are $\nabla f_{\gamma_i}(x) = \nabla f(x) +  \sqrt{\Sigma_i} Z_i$ such that $Z_i \sim t_{\nu}(0, I_d) $ does not depend on $x$, $\nu$ are the degrees of freedom, and scale matrices $\Sigma_i= \diag(\sigma_{1,i}^2, \cdots, \sigma_{d,i}^2)$. Then, the SDE of DSignSGD is
\begin{equation}\label{dcsgd:eq:SDE_HSignSGD_Full_App}
    d X_t = - \frac{2}{N} \sum_{i=1}^{N} \Xi_{\nu} \left( \Sigma_i^{-\frac{1}{2}} \nabla f(X_t) \right) dt + \sqrt{\frac{\eta}{N}}\sqrt{\Tilde{\Sigma}(X_t)} dW_t.
\end{equation}
where $\Xi_{\nu}(x)$ is defined as $\Xi_{\nu}(x) := x \frac{\Gamma\left(\frac{\nu+1}{2}\right)}{\sqrt{\pi \nu} \Gamma\left(\frac{\nu}{2}\right)}{ }_2 F_1\left(\frac{1}{2}, \frac{\nu+1}{2} ; \frac{3}{2} ;-\frac{x^2}{\nu}\right)$, ${ }_2 F_1\left(a, b;c; x\right)$ is the hypergeometric function, and
\begin{equation}
    \Tilde{\Sigma}(X_t) := I_d -  \frac{4}{N}\sum_{i=1}^{N}  \left(\Xi_{\nu} \left( \Sigma_i^{-\frac{1}{2}} \nabla f(X_t) \right) \right)^2.
\end{equation}
\end{corollary}

\begin{proof}
First of all, we observe that
\begin{align}
    & 1 - 2 \mathbb{P}\left(\nabla f_{\gamma_i}(x)<0\right) = 1 - 2 \mathbb{P}\left(\nabla f(x) + \Sigma_i^{\frac{1}{2}} U_i <0\right) = 1 - 2 F_{\nu} \left(-\Sigma_i^{-\frac{1}{2}} \nabla f(x) \right),
\end{align}
where $F_{\nu} \left( x \right)$ is the cumulative function of a $t$ distribution with $\nu$ degrees of freedom. Remembering that
\begin{equation}
    F_{\nu} \left( x \right) = \frac{1}{2}  + \Xi_{\nu}(x),
\end{equation}
we have that
\begin{equation}
    1 - 2 \mathbb{P}\left(\nabla f_{\gamma_i}(x)<0\right) = 1 - 2 \left(\frac{1}{2} + \Xi_{\nu}(-\Sigma_i^{-\frac{1}{2}} \nabla f(x)) \right) = 2 \Xi_{\nu}(\Sigma_i^{-\frac{1}{2}} \nabla f(x)).
\end{equation}
Similarly, one can prove that $\overline{\Sigma_i}$ becomes
\begin{equation}
    \bar \Sigma_i = I_d - 4\diag \left( \Xi_{\nu} \left( \Sigma_i^{-\frac{1}{2}} \nabla f(X_t) \right) \right)^2.
\end{equation}
\end{proof}

\begin{proposition} \label{dcsgd:prop:HSignSGD_three_phases_App}
Under the assumptions of Corollary~\ref{dcsgd:thm:DSignSGD_Theorem_Student_App} and signal-to-noise ratios $Y^i_t := \Sigma_i^{-\frac{1}{2}} \nabla f(X_t)$, let $\psi_{\nu}\in \mathbb{R}$ such that $\vert x \vert>\psi_{\nu} \implies 2 \vert\Xi_{\nu}(x)\vert \sim 1$. Then, the DSignSGD has three phases:
    \begin{enumerate} 
        \item \textbf{Phase~1:} If $ \left\vert Y^i_t  \right\vert>\psi_{\nu}$, the SDE coincides with the ODE of SignGD:
        \begin{equation} \label{dcsgd:sde:HSignSGD_ph1_App}
            d X_t = - \sign ( \nabla f(X_t)) dt;
        \end{equation}
        \item \textbf{Phase~2:}  If $ 1 < \left\vert Y^i_t \right\vert< \psi_{\nu}$:\footnote{Let $m_{\nu}$ and $q_{\nu,1}$ are the slope and intercept of the line secant to the graph of $2\Xi_{\nu}(x)$ between the points $(1,2\Xi_{\nu}(1))$ and $\left(\psi_{\nu},2\Xi_{\nu}\left(\psi_{\nu}\right)\right)$, while $q_{\nu,2}$ is the intercept of the line tangent to the graph of $2\Xi_{\nu}(x)$ and slope $m_{\nu}$, $ (\mathbf{q}^{+}_{\nu})_i := \begin{dcases}
        q_{\nu,2}  & \text{if $\partial_i f(x)>0$ } \\
        -q_{\nu,1} & \text{if $\partial_i f(x)<0$ }
        \end{dcases}$, $(\mathbf{q}^{-})_i := \begin{dcases}
        q_{\nu,1}  & \text{if $\partial_i f(x)>0$ } \\
        -q_{\nu,2} & \text{if $\partial_i f(x)<0$ }
        \end{dcases}$, and $\hat{q}_{\nu}:= \max(q_{\nu,1},q_{\nu,2})$.}
        \begin{enumerate}
            \item $- m_{\nu} \left(\frac{1}{N} \sum_{i=1}^N \Sigma_i^{-\frac{1}{2}} \right) \nabla f(X_t) -  \mathbf{q}_{\nu}^{+} \leq \frac{d \E \left[ X_t \right]}{dt}  \leq - m_{\nu} \left(\frac{1}{N} \sum_{i=1}^N \Sigma_i^{-\frac{1}{2}} \right) \nabla f(X_t) -  \mathbf{q}_{\nu}^{-}$;
            \item $\mathbb{P}\left[ \lVert X_t - \E \left[ X_t \right] \rVert^2_2 > a \right] \leq \frac{\eta}{a} \left( d - \frac{1}{N} \sum_{i=1}^N \lVert  m_{\nu} Y^i_t + \mathbf{q}_{\nu}^{-} \rVert^2_2\right)$;
        \end{enumerate}
        \item \textbf{Phase~3:} If $ \left\vert Y^i_t \right\vert<1$ and $\ell_{\nu} := 2 \Xi_{\nu}^{'}(0)$, the SDE is
        \begin{equation} \label{dcsgd:sde:HSignSGD_ph3_App}
            d X_t = -  \ell_{\mathbf{{\textcolor{Rhodamine}{\nu}}}} \left(\frac{1}{N} \sum_{i=1}^N \Sigma_i^{-\frac{1}{2}} \right) \nabla f(X_t) dt + \sqrt{\frac{\eta}{N}} \sqrt{I_d - \frac{\ell_{\mathbf{{\textcolor{Rhodamine}{\nu}}}}^2}{N} \sum_{i=1}^N \diag \left(\Sigma_i^{-\frac{1}{2}} \nabla f(X_t) \right)^2} d W_t.
        \end{equation}
    \end{enumerate}
\end{proposition}
\begin{proof}
Exploiting the regularity of the $\Xi_{\nu}(x)$ function, we approximate the SDE in \eqref{dcsgd:eq:SDE_HSignSGD_Full_App} in three different regions:
\begin{enumerate}
    \item \textbf{Phase~1:} If $ \left\vert x \right\vert>\psi_{\nu}$, $2\Xi_{\nu}(x) \sim \sign(x)$. Therefore, if $ \left\vert \Sigma_i^{-\frac{1}{2}} \nabla f(X_t) \right\vert>\psi_{\nu}$,
    \begin{enumerate}
        \item $2\Xi_{\nu} \left( \Sigma_i^{-\frac{1}{2}} \nabla f(X_t) \right) \sim \sign \left( \Sigma_i^{-\frac{1}{2}} \nabla f(X_t) \right) = \sign \left( \nabla f(X_t)\right) $;
        \item $4\Xi_{\nu} \left( \Sigma_i^{-\frac{1}{2}} \nabla f(X_t) \right)^2 \sim \sign \left( \Sigma_i^{-\frac{1}{2}} \nabla f(X_t) \right)^2 = (1, \dots, 1) $.
    \end{enumerate}
    Therefore,
    \begin{align}
        d X_t \sim - \sign ( \nabla f(X_t)) dt;
    \end{align}
    \item \textbf{Phase~2:} If $ 1 <  x < \psi_{\nu}$, we have that
    \begin{equation}
        m_{\nu} x + q_{\nu,1} < 2\Xi_{\nu}(x) < m_{\nu} x + q_{\nu,2}.
    \end{equation}
    Analogously, if $ -\psi_{\nu} <  x < -1$
    \begin{equation}
        m_{\nu} x - q_{\nu,2} < 2\Xi_{\nu}(x) < m_{\nu} x - q_{\nu,1}.
    \end{equation}
    Therefore, we have that if $ 1 < \left\vert Y_t^i \right\vert < \psi_{\nu}$, then
    \begin{enumerate}
        \item \begin{equation}
       m_{\nu} \Sigma_i^{-\frac{1}{2}} \nabla f(X_t) + \mathbf{q}_{\nu}^{-} < 2 \Xi_{\nu} \left( \Sigma_i^{-\frac{1}{2}} \nabla f(X_t) \right) < m_{\nu} \Sigma_i^{-\frac{1}{2}} \nabla f(X_t) + \mathbf{q}_{\nu}^{+}.
    \end{equation}
    Therefore,
    \begin{equation}
                -m_{\nu} \left(\frac{1}{N} \sum_{i=1}^N \Sigma_i^{-\frac{1}{2}} \right) \nabla f(X_t) - \mathbf{q}_{\nu}^{+} \leq \frac{d \E \left[ X_t \right]}{dt}  \leq -m_{\nu}\left(\frac{1}{N} \sum_{i=1}^N \Sigma_i^{-\frac{1}{2}} \right) \nabla f(X_t) + \mathbf{q}_{\nu}^{-};
            \end{equation}
    \item Similar to the above,
    \begin{equation*}
        \left(  m_{\nu} \Sigma_i^{-\frac{1}{2}} \nabla f(X_t) + \mathbf{q}_{\nu}^{-} \right)^2 \leq 4 \Xi_{\nu} \left( \Sigma_i^{-\frac{1}{2}} \nabla f(X_t) \right)^2 \leq \left(m_{\nu} \Sigma_i^{-\frac{1}{2}} \nabla f(X_t) + \mathbf{q}_{\nu}^{+} \right)^2.
    \end{equation*}
    Therefore,
    \begin{align}
        \mathbb{P}\left[ \lVert X_t - \E \left[ X_t \right] \rVert^2_2 > a \right] & \leq \mathbb{P}\left[ \exists j \text{ s.t. }\vert X^j_t - \E \left[ X^j_t \right] \vert^2 > a \right] \\
        & \leq \sum_j \mathbb{P}\left[\vert X^j_t - \E \left[ X^j_t \right] \vert > \sqrt{a} \right] \nonumber \\
        &  \leq \frac{\eta}{a} \sum_j \left( 1 - \frac{4}{N}\sum_{i=1}^{N}\Xi_{\nu}\left((\Sigma_i)_{j}^{-\frac{1}{2}} \partial_j f(X_t) \right) ^2\right) \\
        & < \frac{\eta}{a} \left( d - \frac{1}{N}\sum_{i=1}^N \lVert  m_{\nu} \Sigma_i^{-\frac{1}{2}} \nabla f(X_t) + \mathbf{q}_{\nu}^{-} \rVert^2_2\right).
    \end{align}
    
    \end{enumerate}
    \item  \textbf{Phase~3:} If $ \left\vert x \right\vert<1$, $2 \Xi_{\nu} (x) \sim \ell_{\nu} x$ for $\ell_{\nu} := 2 \Xi_{\nu}^{'}(0)$. Therefore, if $ \left\vert \Sigma_i^{-\frac{1}{2}} \nabla f(X_t) \right\vert<1$,
    \begin{enumerate}
        \item $2 \Xi_{\nu} \left(\Sigma_i^{-\frac{1}{2}} \nabla f(X_t) \right) \sim \ell_{\nu} \Sigma_i^{-\frac{1}{2}} \nabla f(X_t) $;
        \item $ 4\left(\Xi_{\nu} \left(\Sigma_i^{-\frac{1}{2}} \nabla f(X_t) \right) \right) ^2 \sim \ell_{\nu}^2 \left(  \Sigma_i^{-\frac{1}{2}} \nabla f(X_t)\right)^2$.
    \end{enumerate}
    Therefore,
    \begin{align}
        d X_t = -  \ell_{\mathbf{{\textcolor{Rhodamine}{\nu}}}} \left(\frac{1}{N} \sum_{i=1}^N \Sigma_i^{-\frac{1}{2}} \right) \nabla f(X_t) dt + \sqrt{\frac{\eta}{N}} \sqrt{I_d - \frac{\ell_{\mathbf{{\textcolor{Rhodamine}{\nu}}}}^2}{N} \sum_{i=1}^N \diag \left(\Sigma_i^{-\frac{1}{2}} \nabla f(X_t) \right)^2} d W_t.
    \end{align}
\end{enumerate}
\end{proof}

\begin{theorem}
Let $f$ be $\mu$-strongly convex, $\tr(\nabla^2 f(x)) < \mathcal{L}_{\tau}$, $\Sigma_i \leq \sigma_{\text{max}, i}^2$, $S_t:=f(X_t) - f(X_*)$, and $\sigma_{\mathcal{H},j}$ be the harmonic mean of $\{(\sigma_{\text{max}, i})^j \}$. Then, if all clients are in
\begin{enumerate}
    \item Phase~1, the loss will reach $0$ before $t_* = 2 \sqrt{\frac{S_0}{\mu}}$ because $S_t \leq \frac{1}{4} \left( \sqrt{\mu}t - 2 \sqrt{S_0}\right)^2$;
    \item Phase~2, $ \E[S_t] \leq S_0 e^{- 2 \mu \Delta t} +  \frac{\eta (\mathcal{L}_{\tau} - \mu d \hat{q}^2)}{2 N} \frac{1}{ 2 \mu \Delta} \left(1 - e^{- 2 \mu \Delta t}\right)$ with $\Delta:=  m_{\nu} \sigma_{\mathcal{H},1}^{-1} + \frac{\eta \mu m_{\nu}^2}{2 N} \sigma_{\mathcal{H},2}^{-1}$;
    \item Phase~3, $ \E[S_t] \leq S_0 e^{- 2 \mu \Delta t} +  \frac{\eta \mathcal{L}_{\tau}}{2 N} \frac{1}{ 2 \mu \Delta} \left(1 - e^{- 2 \mu \Delta t}\right)$ with $\Delta:=  \ell_{\nu} \sigma_{\mathcal{H},1}^{-1} + \frac{\eta \mu \ell_{\nu}^2}{2 N} \sigma_{\mathcal{H},2}^{-1}$.
\end{enumerate}
\end{theorem}
\begin{proof}
Let us prove the above phase by phase:

\textbf{For Phase~1},
\begin{equation}
        d(f(X_t) - f(X_*)) = - \nabla f(X_t) \sign ( \nabla f(X_t))dt = -\lVert \nabla f(X_t)\rVert_1 dt\leq -\lVert \nabla f(X_t)\rVert_2 dt.
    \end{equation}
    Since $f$ is $\mu$-PL, we have that $-\lVert \nabla f(X_t)\rVert_2^2<-  2 \mu ( f(X_t) - f(X_*))$, which implies that
    \begin{equation}
            f(X_t) - f(X_*) \leq \frac{1}{4} \left( \sqrt{\mu}t - 2 \sqrt{f(X_0) - f(X_*)}\right)^2,
        \end{equation}
        meaning that the dynamics will stop before $t_* = 2 \sqrt{\frac{f(X_0) - f(X_*)}{\mu}}$;

\textbf{For Phase~2}, using Itô's Lemma on $f$, we have that
\begin{align}
        d (f(X_t) - f(X_*)) & = - \frac{m_{\nu} }{N} \sum_{i=1}^{ N} \nabla f(X_t)^{\top} \Sigma_i^{-\frac{1}{2}} \nabla f(X_t) dt - \nabla f(X_t)^{\top }\mathbf{q}_{\nu}^{-}dt +\frac{\eta \mathcal{L}_{\tau}}{2 N} dt \\
        & +\mathcal{O}(\text{Noise}) - \frac{\eta \mu}{2 N} \frac{1}{N} \sum_{i=1}^{N} \lVert m_{\nu} \Sigma_i^{-\frac{1}{2}} \nabla f(X_t) + \mathbf{q}_{\nu} \rVert_2^2 dt \\
        & \leq - m_{\nu} \sigma_{\mathcal{H},1}^{-1} \lVert \nabla f(X_t) \rVert_2^2  dt - \hat{q}\lVert \nabla f(X_t) \rVert_1 dt+ \frac{\eta \mathcal{L}_{\tau}}{2 N} dt \\
        & + \mathcal{O}(\text{Noise}) - \frac{\eta \mu d \hat{q}^2}{2 N} dt - \frac{\eta m_{\nu}^2 \mu}{2 N} \sigma_{\mathcal{H},2}^{-1} \lVert \nabla f(X_t) \rVert_2^2 dt - \frac{\eta \mu m_{\nu} \sigma_{\mathcal{H},1}^{-1} \hat{q}}{N} \lVert \nabla f(X_t) \rVert_1 dt \\
        &  \leq - \left( m_{\nu} \sigma_{\mathcal{H},1}^{-1} + \frac{\eta \mu m_{\nu}^2}{2 N} \sigma_{\mathcal{H},2}^{-1} \right) \lVert \nabla f(X_t) \rVert_2^2  dt + \frac{\eta (\mathcal{L}_{\tau} - \mu d \hat{q}^2)}{2 N} dt + \mathcal{O}(\text{Noise}) \\
        & \leq - 2 \mu \left( m_{\nu} \sigma_{\mathcal{H},1}^{-1} + \frac{\eta \mu m_{\nu}^2}{2 N} \sigma_{\mathcal{H},2}^{-1} \right) (f(X_t) - f(X_*))  dt + \frac{\eta (\mathcal{L}_{\tau} - \mu d \hat{q}^2)}{2 N} dt + \mathcal{O}(\text{Noise})
    \end{align}
meaning that
\begin{equation}
    \E[f(X_t) - f(X_*)] \leq (f(X_0) - f(X_*)) e^{- 2 \mu \Delta t} +  \frac{\eta (\mathcal{L}_{\tau} - \mu d \hat{q}^2)}{2 N} \frac{1}{ 2 \mu \Delta} \left(1 - e^{- 2 \mu \Delta t}\right)
\end{equation}
 with $\Delta:=  m_{\nu} \sigma_{\mathcal{H},1}^{-1} + \frac{\eta \mu m_{\nu}^2}{2 N} \sigma_{\mathcal{H},2}^{-1}$, $\sigma_{\mathcal{H},j}$ is the harmonic mean of $\{(\sigma_{\text{max}, i})^j \}$.

\textbf{For Phase~3}, using Itô's Lemma on $f$, we have that
    \begin{align}
        d (f(X_t) - f(X_*)) & = - \frac{\ell_{\nu} }{N} \sum_{i=1}^{ N} \nabla f(X_t)^{\top} \Sigma_i^{-\frac{1}{2}} \nabla f(X_t) dt + \frac{\eta \mathcal{L}_{\tau}}{2 N} dt \\
        & +\mathcal{O}(\text{Noise}) - \frac{\eta}{2 N} \frac{\ell_{\nu}^2}{N} \sum_{i=1}^{N} \lVert \nabla^2 f(X_t) \Sigma_i^{-\frac{1}{2}} \nabla f(X_t) \rVert_2^2 dt \\
        & \leq - \ell_{\nu} \left(\frac{1}{N} \sum_{i=1}^{ N} \frac{1}{\sigma_{\text{max},i}}\right) \lVert \nabla f(X_t) \rVert_2^2  dt + \frac{\eta \mathcal{L}_{\tau}}{2 N} dt \\
        & + \mathcal{O}(\text{Noise}) - \frac{\eta \mu \ell_{\nu}^2}{2 N} \left(\frac{1}{N} \sum_{i=1}^{ N} \frac{1}{\sigma_{\text{max},i}^2}\right) \lVert \nabla f(X_t) \rVert_2^2 dt \\
        & = - \ell_{\nu} \sigma_{\mathcal{H},1}^{-1} \lVert \nabla f(X_t) \rVert_2^2  dt + \frac{\eta \mathcal{L}_{\tau}}{2 N} dt + \mathcal{O}(\text{Noise}) - \frac{\eta \mu \ell_{\nu}^2}{2 N} \sigma_{\mathcal{H},2}^{-1} \lVert \nabla f(X_t) \rVert_2^2 dt \\
        &  \leq - \left( \ell_{\nu} \sigma_{\mathcal{H},1}^{-1} + \frac{\eta \mu \ell_{\nu}^2}{2 N} \sigma_{\mathcal{H},2}^{-1} \right) \lVert \nabla f(X_t) \rVert_2^2  dt + \frac{\eta \mathcal{L}_{\tau}}{2 N} dt + \mathcal{O}(\text{Noise}) \\
        & \leq - 2 \mu \left( \ell_{\nu} \sigma_{\mathcal{H},1}^{-1} + \frac{\eta \mu \ell_{\nu}^2}{2 N} \sigma_{\mathcal{H},2}^{-1} \right) (f(X_t) - f(X_*))  dt + \frac{\eta \mathcal{L}_{\tau}}{2 N} dt + \mathcal{O}(\text{Noise})
    \end{align}
meaning that
\begin{equation}
    \E[f(X_t) - f(X_*)] \leq (f(X_0) - f(X_*)) e^{- 2 \mu \Delta t} +  \frac{\eta \mathcal{L}_{\tau}}{2 N} \frac{1}{ 2 \mu \Delta} \left(1 - e^{- 2 \mu \Delta t}\right)
\end{equation}
 with $\Delta:=  \ell_{\nu} \sigma_{\mathcal{H},1}^{-1} + \frac{\eta \mu \ell_{\nu}^2}{2 N} \sigma_{\mathcal{H},2}^{-1}$, $\sigma_{\mathcal{H},j}$ is the harmonic mean of $\{(\sigma_{\text{max}, i})^j \}$, and $\ell_{\nu} := 2\Xi^{'}_{\nu}(0)$.
\end{proof}

\textbf{Remark:} If not all the clients are in the same Phase, we can upper bound the dynamics of $df_t$ with the case where they are all in the third Phase, which is that of weakest descent.

\begin{theorem}
Let $f$ be $\mu$-PL, $L$-Smooth, $\Sigma_i \leq \sigma_{\text{max}, i}^2$, $S_t:=f(X_t) - f(X_*)$, and $\sigma_{\mathcal{H},j}$ be the harmonic mean of $\{(\sigma_{\text{max}, i})^j \}$. Then, if all clients are in
\begin{enumerate}
    \item Phase~1, the loss will reach $0$ before $t_* = 2 \sqrt{\frac{S_0}{\mu}}$ because $S_t \leq \frac{1}{4} \left( \sqrt{\mu}t - 2 \sqrt{S_0}\right)^2$;
    \item Phase~2, $ \E[S_t] \leq S_0 e^{- 2 \mu \Delta t} +  \frac{\eta L d}{4 \mu \Delta N} \left(1 - e^{- 2 \mu \Delta t}\right)$ with $\Delta:=  m_{\nu} \sigma_{\mathcal{H},1}^{-1}$;
    \item Phase~3, $ \E[S_t] \leq S_0 e^{- 2 \mu \Delta t} +  \frac{\eta L d}{4 \mu \Delta N} \left(1 - e^{- 2 \mu \Delta t}\right)$ with $\Delta:=  \ell_{\nu} \sigma_{\mathcal{H},1}^{-1}$;
\end{enumerate}
\end{theorem}
\begin{proof}
Let us prove the above phase by phase:

\textbf{For Phase~1},
\begin{equation}
        d(f(X_t) - f(X_*)) = - \nabla f(X_t) \sign ( \nabla f(X_t))dt = -\lVert \nabla f(X_t)\rVert_1 dt\leq -\lVert \nabla f(X_t)\rVert_2 dt.
    \end{equation}
    Since $f$ is $\mu$-PL, we have that $-\lVert \nabla f(X_t)\rVert_2^2<-  2 \mu ( f(X_t) - f(X_*))$, which implies that
    \begin{equation}
            f(X_t) - f(X_*) \leq \frac{1}{4} \left( \sqrt{\mu}t - 2 \sqrt{f(X_0) - f(X_*)}\right)^2,
        \end{equation}
        meaning that the dynamics will stop before $t_* = 2 \sqrt{\frac{f(X_0) - f(X_*)}{\mu}}$;

\textbf{For Phase~2}, using Itô's Lemma on $f$, we have that
\begin{align}
        d (f(X_t) - f(X_*)) & = - \frac{m_{\nu} }{N} \sum_{i=1}^{ N} \nabla f(X_t)^{\top} \Sigma_i^{-\frac{1}{2}} \nabla f(X_t) dt - \nabla f(X_t)^{\top }\mathbf{q}_{\nu}^{-}dt +\frac{\eta L d}{2 N} dt \\
        & \leq - 2 \mu  m_{\nu} \sigma_{\mathcal{H},1}^{-1} (f(X_t) - f(X_*))  dt + \frac{\eta L d }{2 N} dt + \mathcal{O}(\text{Noise})
    \end{align}
which implies the thesis.

\textbf{For Phase~3}, using Itô's Lemma on $f$, we have that
\begin{align}
        d (f(X_t) - f(X_*)) & = - \frac{\ell_{\nu} }{N} \sum_{i=1}^{ N} \nabla f(X_t)^{\top} \Sigma_i^{-\frac{1}{2}} \nabla f(X_t) dt - \nabla f(X_t)^{\top }\mathbf{q}_{\nu}^{-}dt +\frac{\eta L d}{2 N} dt \\
        & \leq - 2 \mu  \ell_{\nu} \sigma_{\mathcal{H},1}^{-1} (f(X_t) - f(X_*))  dt + \frac{\eta L d }{2 N} dt + \mathcal{O}(\text{Noise})
    \end{align}
which implies the thesis.
\end{proof}

\begin{theorem}
    If $f$ is $L$-smooth, we use a learning rate scheduler $\eta_t$ such that $\phi^i_t = \int_0^t (\eta_s)^i ds$, $\phi^1_t \overset{t \rightarrow \infty}{\rightarrow} \infty$, $\frac{\phi^2_t}{\phi^1_t} \overset{t \rightarrow \infty}{\rightarrow} 0$, and $\Sigma_i \leq \sigma_{\text{max}, i}^2$.

    \begin{enumerate}
        \item In Phase~1, $\lVert \nabla f\left(X_{\Tilde{t}^1}\right)\rVert_1 \leq \frac{f(X_0) - f(X_*)}{\phi_t^1} \overset{t \rightarrow \infty}{\rightarrow} 0$;
        \item In Phase~2,
        \begin{equation}
         m_{\nu} \E \lVert \nabla f\left(X_{\Tilde{t}^{(1,2)}}\right)\rVert_2^2 + \hat{q}  \sigma_{\mathcal{H},1} \E \lVert \nabla f\left(X_{\Tilde{t}^{(2,2)}}\right)\rVert_1  \leq \frac{ \sigma_{\mathcal{H},1}}{\phi^1_t} \left( f(X_0) - f(X_*) + \frac{\eta L d \phi_t^2}{2 N} \right) \overset{t \rightarrow \infty}{\rightarrow} 0;
    \end{equation}
        \item In Phase~3,
        \begin{equation}
        \ell_{\nu} \E \lVert \nabla f\left(X_{\Tilde{t}^{3}}\right)\rVert_2^2 \leq \frac{ \sigma_{\mathcal{H},1}}{\phi^1_t} \left( f(X_0) - f(X_*) + \frac{\eta L d \phi_t^2}{2 N} \right) \overset{t \rightarrow \infty}{\rightarrow} 0.
    \end{equation}
    \end{enumerate}
Above, $\Tilde{t}^1$, $\Tilde{t}^{(1,2)}$, $\Tilde{t}^{(2,2)}$, and $\Tilde{t}^3$ are random times with distribution $\frac{\eta_t}{\phi^1_t}$.

\end{theorem}
\begin{proof}
Let us prove the above phase by phase:

\textbf{For Phase~1}, \begin{align}
        d(f(X_t) - f(X_*)) & = - \eta_t \nabla f(X_t) \sign ( \nabla f(X_t)) dt = - \eta_t \lVert \nabla f(X_t)\rVert_1 dt \\
        & = - \phi_t^1 \frac{\eta_t \lVert \nabla f(X_t)\rVert_1 }{\phi_t^1} dt
    \end{align}
    Therefore, by integrating over time and using the law of the unconscious statistician
    \begin{equation}
        \lVert \nabla f\left(X_{\Tilde{t}^1}\right)\rVert_1 \leq \frac{f(X_0) - f(X_*)}{\phi_t^1} \overset{t \rightarrow \infty}{\rightarrow} 0;
    \end{equation}
where $\Tilde{t}^1$ is a random time with distribution $\frac{\eta_t}{\phi^1_t}$;
\end{proof}

\textbf{For Phase~2}, using Itô's Lemma on $f$, we have that
\begin{align}
        d (f(X_t) - f(X_*)) &  \leq - \eta_t  m_{\nu} \sigma_{\mathcal{H},1}^{-1}\lVert \nabla f(X_t) \rVert_2^2  dt - \eta_t \hat{q} \lVert \nabla f(X_t) \rVert_1 dt + \eta_t^2 \frac{\eta L d}{2 N} dt + \mathcal{O}(\text{Noise})
    \end{align}
Therefore, by integrating over time and using the law of the unconscious statistician we have
    \begin{equation}
         m_{\nu} \E \lVert \nabla f\left(X_{\Tilde{t}^{(1,2)}}\right)\rVert_2^2 + \hat{q}  \sigma_{\mathcal{H},1} \E \lVert \nabla f\left(X_{\Tilde{t}^{(2,2)}}\right)\rVert_1  \leq \frac{ \sigma_{\mathcal{H},1}}{\phi^1_t} \left( f(X_0) - f(X_*) + \frac{\eta L d \phi_t^2}{2 N} \right) \overset{t \rightarrow \infty}{\rightarrow} 0,
    \end{equation}
where $\Tilde{t}^{(1,2)}$, $\Tilde{t}^{(2,2)}$, and $\Tilde{t}^3$ are random times with distribution $\frac{\eta_t}{\phi^1_t}$;

\textbf{For Phase~3}, using Itô's Lemma on $f$, we have that
\begin{align}
        d (f(X_t) - f(X_*)) &  \leq - \eta_t  \ell_{\nu} \sigma_{\mathcal{H},1}^{-1}\lVert \nabla f(X_t) \rVert_2^2  dt + \eta_t^2 \frac{\eta L d}{2 N} dt + \mathcal{O}(\text{Noise})
    \end{align}
Therefore, by integrating over time and using the law of the unconscious statistician we have
    \begin{equation}
         \ell_{\nu} \E \lVert \nabla f\left(X_{\Tilde{t}^{3}}\right)\rVert_2^2 \leq \frac{ \sigma_{\mathcal{H},1}}{\phi^1_t} \left( f(X_0) - f(X_*) + \frac{\eta L d \phi_t^2}{2 N} \right) \overset{t \rightarrow \infty}{\rightarrow} 0,
    \end{equation}
where $\Tilde{t}^3$ is a random time with distribution $\frac{\eta_t}{\phi^1_t}$.

\subsection{Scaling Laws}

\begin{proposition}\label{dcsgd:prop:DSignSGD_ScalingLaws}
    Let the batch size be $ \delta B$, learning rate $\kappa \eta$, and $\alpha N$ clients. Let $K_1 := \ell_{\nu} \sqrt{B} \sigma_{\mathcal{H},1}^{-1}$ and $K_2:=\frac{ \eta \ell_{\nu}^2 B \mu \sigma_{\mathcal{H},2}^{-1}}{2 N}$. The scaling laws (involving only two parameters at the time) to preserve the performance independently of $\delta$, $\kappa$, and $\alpha$, are:
    \begin{table}[ht]
    \centering
    \begin{tabular}{|c|c|}
        \hline
        \textbf{Scaling Law} & \textbf{Implication}\\
        \hline
        $\alpha = \frac{1}{\sqrt{\delta}} + \frac{K_2}{K_1} \left( \frac{1}{\sqrt{\delta}} - \sqrt{\delta} \right) $ & BS $\downarrow \implies$ clients $\uparrow$\\
        \hline
        $\alpha = \kappa$ & LR $\uparrow \implies$ clients $\uparrow$\\
        \hline
        $\kappa = \frac{\sqrt{\delta}}{1 + \frac{K_1}{K_2}(1 -\delta)}$ & BS $\uparrow \implies$ clients $\uparrow$\\
        \hline
    \end{tabular}
    \caption{Summary of Trade-Offs Between Parameters (LR = Learning Rate and BS = Batch Size).}
\end{table}
Finally, we observe that if $\frac{K_1}{K_2}\sim 0$, for example when $N \gg 1$, then these rules can be summarized as $\frac{\kappa}{\alpha \sqrt{\delta}}=1$, which recover the Scaling Laws of Adam and RMSprop as well as allow for the enhanced design flexibility of the distributed setting.
\end{proposition}
\begin{proof}
Let us focus on Phase~3, which is when the dynamics reaches stability. Using Itô's Lemma on $f$ we have that
    \begin{align}
        d (f(X_t) - f(X_*)) & = - \frac{ \kappa}{\alpha N} \sum_{i=1}^{\alpha N} \ell_{\nu} \sqrt{\delta B} \nabla f(X_t)^{\top} \Sigma_i^{-\frac{1}{2}} \nabla f(X_t) dt + \frac{\eta \kappa^2  \mathcal{L}_{\tau}}{2 \alpha N} dt \\
        & +\mathcal{O}(\text{Noise}) - \frac{\eta \kappa^2}{2 \alpha N} \frac{\ell_{\nu}^2 B \delta}{\alpha N} \sum_{i=1}^{\alpha N} \lVert \nabla^2 f(X_t) \Sigma_i^{-\frac{1}{2}} \nabla f(X_t) \rVert_2^2 dt \\
        & \leq - (2\mu \kappa \ell_{\nu} \sqrt{\delta B}) \left(\frac{1}{\alpha N}\sum_{i=1}^{\alpha
         N} \frac{1}{\sigma_{\text{max},i}} \right)(f(X_t) - f(X_*)) dt + \frac{\eta \kappa^2  \mathcal{L}_{\tau}}{2 \alpha N} dt \\
        & +\mathcal{O}(\text{Noise}) - \frac{2 \mu^2 \eta \kappa^2}{2 \alpha N} \ell_{\nu}^2 B \delta\left(\frac{1}{\alpha N}\sum_{i=1}^{\alpha
         N} \frac{1}{\sigma_{\text{max},i}^2} \right)(f(X_t) - f(X_*))dt,
    \end{align}
meaning that
\begin{equation}
    \E[f(X_t) - f(X_*)] \leq (f(X_0) - f(X_*)) e^{- 2 \mu \Delta t} +  \frac{\eta \kappa^2}{2 \alpha N} \frac{\mathcal{L}_{\tau}}{ 2 \mu \Delta} \left(1 - e^{- 2 \mu \Delta t}\right)
\end{equation}
 with $\Delta:= \left( \ell_{\nu} \kappa \sqrt{\delta B} \sigma_{\mathcal{H},1}^{-1} + \frac{ \eta \kappa^2}{2\alpha N} \ell_{\nu}^2 \delta B \mu \sigma_{\mathcal{H},2}^{-1}  \right)$.

 The asymptotic limit is thus:

\begin{equation}
    \frac{\eta \mathcal{L}_{\tau}}{4 \mu N} \frac{\kappa}{\alpha \sqrt{\delta}} \frac{1}{ \ell_{\nu} \sqrt{B} \sigma_{\mathcal{H},1}^{-1} +  \frac{ \eta \ell_{\nu}^2 B \mu \sigma_{\mathcal{H},2}^{-1}}{2 N}  \frac{\kappa \sqrt{\delta}}{\alpha}}.
\end{equation}
To maintain the performance of DSignSGD independently of $\alpha$, $\kappa$, and $\delta$, we need to solve the following equation:
\begin{equation}
    \frac{\eta \mathcal{L}_{\tau}}{4 \mu N} \frac{\kappa}{\alpha \sqrt{\delta}} \frac{1}{ \ell_{\nu} \sqrt{B} \sigma_{\mathcal{H},1}^{-1} +  \frac{ \eta \ell_{\nu}^2 B \mu \sigma_{\mathcal{H},2}^{-1}}{2 N}  \frac{\kappa \sqrt{\delta}}{\alpha}} = \frac{\eta \mathcal{L}_{\tau}}{4 \mu N}  \frac{1}{ \ell_{\nu} \sqrt{B} \sigma_{\mathcal{H},1}^{-1} +  \frac{ \eta \ell_{\nu}^2 B \mu \sigma_{\mathcal{H},2}^{-1}}{2 N}}.
\end{equation}
 To provide easily interpretable and actionable scaling laws, we fix one of the three parameters to $1$ and find the relationship between the others. With simple math, the claim follows.
\end{proof}

\subsection{Stationary Distribution}

\begin{proposition}
\label{dcsgd:prop:HSignSGD_StaDistr_App}
Let $H = \diag (\lambda_1, \dots, \lambda_d)$, $M_t:=e^{-2\left( \ell_{\nu} \Sigma_{\mathcal{H},1} H + \frac{\eta}{2 N}\ell_{\nu}^2 \Sigma_{\mathcal{H},2} H^2 \right) t}$ where $\Sigma_{\mathcal{H},1}=\frac{1}{N}\sum_{i=1}^{N} \Sigma_i^{-\frac{1}{2}}$, and $\Sigma_{\mathcal{H},2}=\frac{1}{N}\sum_{i=1}^{N} \Sigma_i^{-1}$. Then,
\begin{enumerate}
    \item $\E  \left[ X_t \right] = e^{- \ell_{\nu} \Sigma_{\mathcal{H},1} H t} X_0 \overset{t \rightarrow \infty}{\rightarrow} 0 $;
    \item $ Cov\left[ X_t \right] = \left( M_t - e^{-2 \ell_{\nu} \Sigma_{\mathcal{H},1} H t} \right) X_0^2 + \frac{\eta}{2 N} \left( \ell_{\nu}I_d  + \frac{\eta}{2 N}\ell_{\nu}^2 \Sigma_{\mathcal{H},2} \Sigma_{\mathcal{H},1}^{-1} H\right)^{-1} H^{-1} \Sigma_{\mathcal{H},1}^{-1} \left( I_d - M_t \right),$\\ which as $t\to\infty$ converges to $\frac{\eta}{2 N} \left( \ell_{\nu}I_d  + \frac{\eta}{2 N}\ell_{\nu}^2 \Sigma_{\mathcal{H},2} \Sigma_{\mathcal{H},1}^{-1} H\right)^{-1} H^{-1} \Sigma_{\mathcal{H},1}^{-1}$.
\end{enumerate}
\end{proposition}
\begin{proof}
    The proof mimics that of Proposition~\ref{dcsgd:prop:DCSGD_StaDistr_App}.
\end{proof}

\section{Experiments} \label{dcsgd:app:Exper}
In this section, we provide the modeling choices and instructions to replicate our experiments.

The code is implemented in Python 3 \citep{10.5555/1593511} mainly using NumPy \citep{harris2020array}, scikit-learn \citep{scikit-learn}, and JAX \citep{jax2018github}.

\subsection{SDE Validation (Figure~\ref{dcsgd:fig:SDEs})}
In this subsection, we describe the experiments we run to produce Figure~\ref{dcsgd:fig:SDEs}: The trajectories of the SDEs match those of the respective algorithms on average. Additionally, the SDEs and the algorithms move at the same speed.

\paragraph{DSGD - Rosenbrock.} This paragraph refers to the \textit{upper-left} of Figure~\ref{dcsgd:fig:SDEs}. The loss function is the Rosenbrock function with parameters $a=1$ and $b=100$. We run DSGD for $10000$ epochs as we calculate the full gradient and inject it with Gaussian noise $Z \sim \mathcal{N}(0, \sigma^2 I_d)$ where $\sigma=100$. The learning rate is $\eta =0.001$ and $N=10$. Similarly, we integrate the DSGD SDE (Theorem~\ref{dcsgd:thm:DSGD_Theorem}) with Euler-Maruyama  (Algorithm~\ref{app:algo:euler_maruyama}) with $\Delta t = \eta$. Results are averaged over $5000$ runs. We plot the averaged trajectories and observe that they overlap to a great degree of agreement.

\paragraph{DCSGD - Embedded Saddle.} This paragraph refers to the \textit{upper-right} of Figure~\ref{dcsgd:fig:SDEs}. We optimize the function $f(x) = \frac{x^{\top} H x}{2}  + \frac{1}{4}\lambda \sum_{i=1}^2 x_i^4 -  \frac{\xi}{3}\sum_{i=1}^2 x_i^3$ where $H = \diag(1,-2)$, $\lambda=1$, and $\xi = 1$. We run DCSGD with Rand-$k$ as $k=1$ for $1000$ epochs as we calculate the full gradient and inject it with Gaussian noise $Z \sim \mathcal{N}(0, \sigma^2 I_d)$ where $\sigma=10$. The learning rate is $\eta =0.1$ and $N=10$. Similarly, we integrate the DCSGD SDE (Theorem~\ref{dcsgd:thm:DCSGD_Theorem}) with Euler-Maruyama  (Algorithm~\ref{app:algo:euler_maruyama}) with $\Delta t = \eta$. Results are averaged over $5000$ runs. We plot the averaged trajectories and observe that they overlap to a great degree of agreement.

\paragraph{DSignSGD - Convex Quadratic Function.} This paragraph refers to the \textit{bottom-left} of Figure~\ref{dcsgd:fig:SDEs}. We optimize the function $f(x) = \frac{x^{\top} H x}{2}$ where $H = \diag(5,5)$. We run DSignSGD for $3000$ epochs as we calculate the full gradient and inject it with Gaussian noise $Z \sim \mathcal{N}(0, \diag(\sigma_i^2))$ where $\sigma_i=0.01*(1+i)$, the learning rate is $\eta =0.001$ and $N=10$. Similarly, we integrate the DSignSGD SDE (Theorem~\ref{dcsgd:thm:DSignSGD_Theorem}) with Euler-Maruyama  (Algorithm~\ref{app:algo:euler_maruyama}) with $\Delta t = \eta$. Results are averaged over $5000$ runs. We plot the averaged trajectories and observe that they overlap to a great degree of agreement.

\paragraph{DNN on Breast Cancer Dataset \citep{Dua:2019}.} This paragraph refers to the \textit{bottom-right} of Figure~\ref{dcsgd:fig:SDEs}. The DNN has $10$ dense layers with $20$ neurons each activated with a ReLU. We minimize the binary cross-entropy loss. We run DCSGD with Rand-$k$ and $k=1000$, $d=1502$, and for $30000$ epochs as we calculate the full gradient and inject it with Gaussian noise $Z \sim \mathcal{N}(0, \sigma^2 I_d)$ where $\sigma=0.0001$. The learning rate is $\eta =0.1$ and $N=3$. Similarly, we integrate the DCSGD SDE (Theorem~\ref{dcsgd:thm:DCSGD_Theorem}) with Euler-Maruyama  (Algorithm~\ref{app:algo:euler_maruyama}) with $\Delta t = \eta$. Results are averaged over $3$ runs and the shaded areas are the average $\pm$ the standard deviation.

\subsection{DCSGD - Scaling Laws (Figure~\ref{dcsgd:fig:DCSGD_ScalLaw})}

\begin{figure}%
\subfloat{{\includegraphics[width=0.49\linewidth]{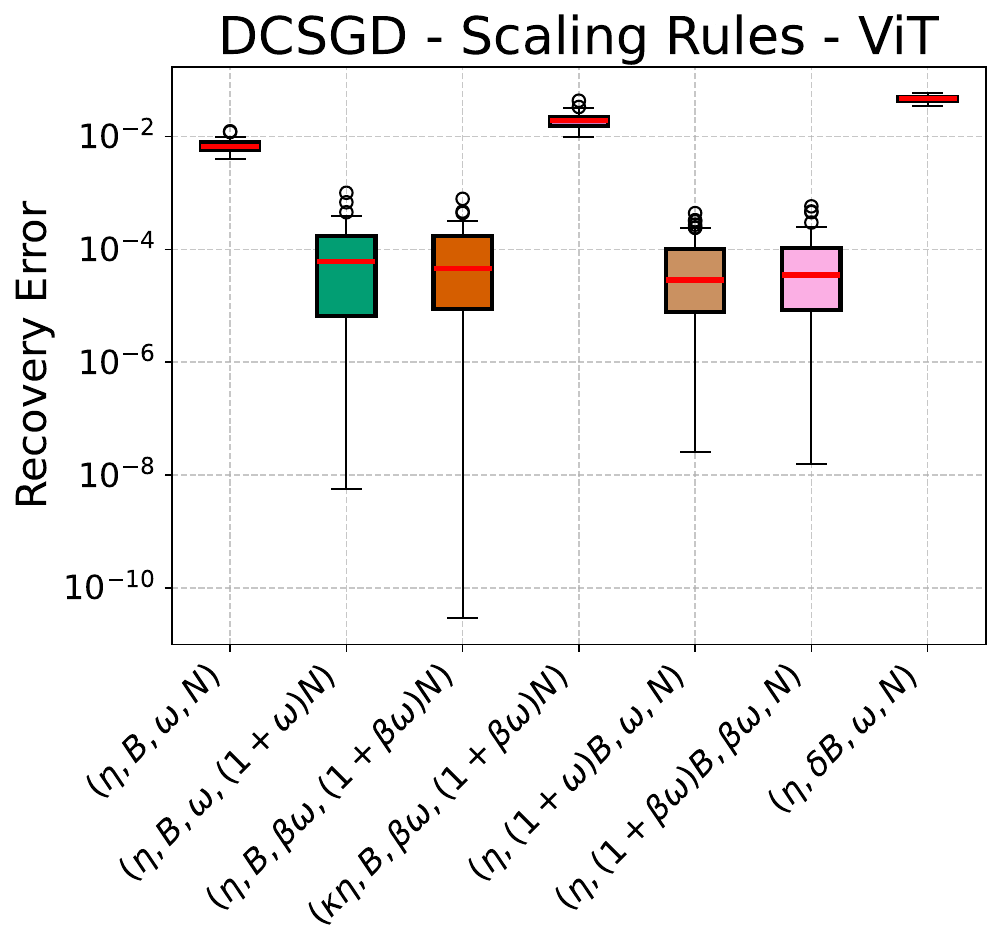} }}
    \subfloat{{\includegraphics[width=0.49\linewidth]{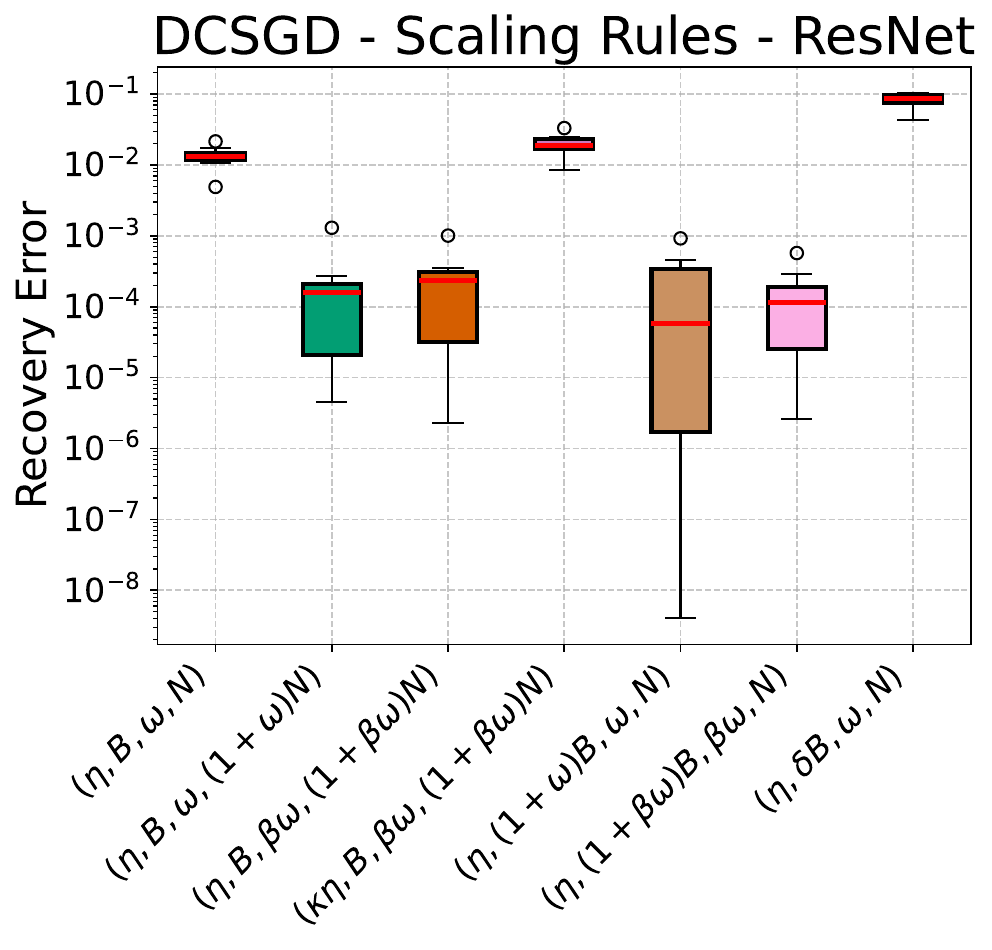} }} \\
    \caption{Box plot of the error between the last iterate of DSGD base run and the runs of DCSGD with the different combinations of hyperparameters: Those runs that follow our Scaling Laws achieve a much smaller error than those that do not.}
    \label{dcsgd:fig:Boxplot_DCSGD}%
\end{figure}

\paragraph{Transformer on MNIST \citep{deng2012mnist}.} This paragraph refers to the \textit{left} of Figure~\ref{dcsgd:fig:DCSGD_ScalLaw}. The architecture is a scaled-down version of \citep{dosovitskiy2020image}, where the hyperparameters are \textit{patch size}=$28$, \textit{out features}=$10$, \textit{width}=$48$, \textit{depth}=$3$, \textit{num heads}=$6$, and \textit{dim ffn}=$192$. We minimize the cross-entropy loss. In this experiment, we run DSGD with some hyperparameters $(\eta, B, N)$ for $1000$ epochs. Then, we need to verify the scaling laws in Proposition~\ref{dcsgd:prop:DCSGD_RecoverLaws_Main}, meaning that we run DCSGD with hyperparameters that follow the rules reported there and confirm that they indeed recover the performance of DSGD. Then, we also run DCSGD with combinations of hyperparameters that do not do so and indeed they do not recover the performance of DSGD. In all our experiments, we calculate the full gradient and inject it with Gaussian noise $Z \sim \mathcal{N}(0, \sigma^2 I_d)$ where $\sigma=0.01$ which corresponds to $B=1$. The learning rate is $\eta=0.01$ and the number of clients is $N=3$. DCSGD($\eta,B,\omega, N$) is with $\omega=1$ and indeed does not perform as DSGD($\eta,B,N$). DCSGD($\eta,B,\omega, (1 + \omega)N$) almost recovers the performance of DSGD($\eta,B,N$). The same with  DCSGD($\eta, B, \beta \omega, (1 + \beta \omega )N$),  DCSGD($\eta,(1+\omega) B, \omega, N$), and  DCSGD($\eta,(1+\beta \omega) B, \beta \omega, N$) for $\beta =2$. On the contrary, neither DCSGD($\kappa \eta, B, \beta \omega, (1 + \beta \omega) N$) for $\kappa=3$ nor DCSGD($\eta, \delta B, \omega,  N$) for $\delta=1/3$ do so because they do not satisfy our scaling laws. See Figure~\ref{dcsgd:fig:Boxplot_DCSGD} for a boxplot comparing the errors at the last iterate: Clearly, those hyperparameter combinations that do not follow our prescriptions behave much differently than those that do follow our rules. Results are averaged over $50$ runs.

\paragraph{ResNet on CIFAR-10 \citep{krizhevsky2009learning}.} This paragraph refers to the \textit{left} of Figure~\ref{dcsgd:fig:DCSGD_ScalLaw}. The ResNet has a $(3,3,32)$ convolutional layer with stride $1$, followed by a ReLU activation, a second $(3,3,32)$ convolutional layer with stride $1$, followed by a residual connection from the first convolutional layer, then a $(2,2)$ max pool layer with stride $(2,2)$. Then the activations are flattened and passed through a dense layer that compresses them into $128$ dimensions, a final ReLU activation, and a final dense layer into the output dimension $10$. The output finally goes through a softmax as we minimize the cross-entropy loss. In this experiment, we run DSGD with some hyperparameters $(\eta, B, N)$. Then, we need to verify the scaling laws in Proposition~\ref{dcsgd:prop:DCSGD_RecoverLaws_Main}, meaning that we run DCSGD with hyperparameters that follow the rules reported there and confirm that they indeed recover the performance of DSGD. Then, we also run it with a combination that does not do so and indeed it does not recover the performance of DSGD. In all our experiments, we calculate the full gradient and inject it with Gaussian noise $Z \sim \mathcal{N}(0, \sigma^2 I_d)$ where $\sigma=0.01$ which corresponds to $B=1$. The learning rate is $\eta=0.01$ and the number of clients is $N=3$. DCSGD($\eta,B,\omega, N$) is with $\omega=1$ and indeed does not perform as DSGD($\eta,B,N$). DCSGD($\eta,B,\omega, (1 + \omega)N$) almost recovers the performance of DSGD($\eta,B,N$). The same with  DCSGD($\eta, B, \beta \omega, (1 + \beta \omega )N$),  DCSGD($\eta,(1+\omega) B, \omega, N$), and  DCSGD($\eta,(1+\beta \omega) B, \beta \omega, N$) for $\beta =2$. On the contrary, neither DCSGD($\kappa \eta, B, \beta \omega, (1 + \beta \omega) N$) for $\kappa=3$ nor DCSGD($\eta, \delta B, \omega,  N$) for $\delta=1/3$ do so because they do not satisfy our scaling laws. See Figure~\ref{dcsgd:fig:Boxplot_DCSGD} for a boxplot comparing the errors at the last iterate: Clearly, those hyperparameter combinations that do not follow our prescriptions behave much differently than those that do follow our rules. Results are averaged over $10$ runs.

\subsection{DSignSGD - Bound and Linear Speedup (Figure~\ref{dcsgd:fig:DSignSGD_Insights})}

\paragraph{Bound - Left.} In this paragraph, we describe how we validated the existence of the phases of DSignSGD as predicted in Theorem~\ref{dcsgd:thm:DSignSGD_Convergence}. We run DSignSGD with $\eta=0.001$ for $800$ epochs, $N=12$ as we optimize function is $f(x) = \frac{x^{\top}H x}{2}$ for $H = \diag(2)$, and inject Gaussian noise with covariance matrix $\Sigma = \sigma^2 I_d$ where $\sigma = 0.1$ on the full gradient. We plot the bounds as per Theorem~\ref{dcsgd:thm:DSignSGD_Convergence} and confirm that they indeed match or bound the dynamics of the loss as prescribed. Results are averaged over $100$ runs.

\paragraph{Linear Speedup - Right.} In this paragraph, we describe how we validated the linear speedup of DSignSGD on the ViT described above. We run DSignSGD as we calculate the full gradient and inject it with Gaussian noise $Z \sim \mathcal{N}(0, \sigma^2 I_d)$ where $\sigma=1$, $\eta=0.01$ and $N \in \{1,2,4,8,16 \}$. Results are averaged over $3$ runs.

\subsection{DSignSGD - Scaling Laws (Figure~\ref{dcsgd:fig:DSignSGD_ScalLaw})}

\begin{figure}%
\subfloat{{\includegraphics[width=0.49\linewidth]{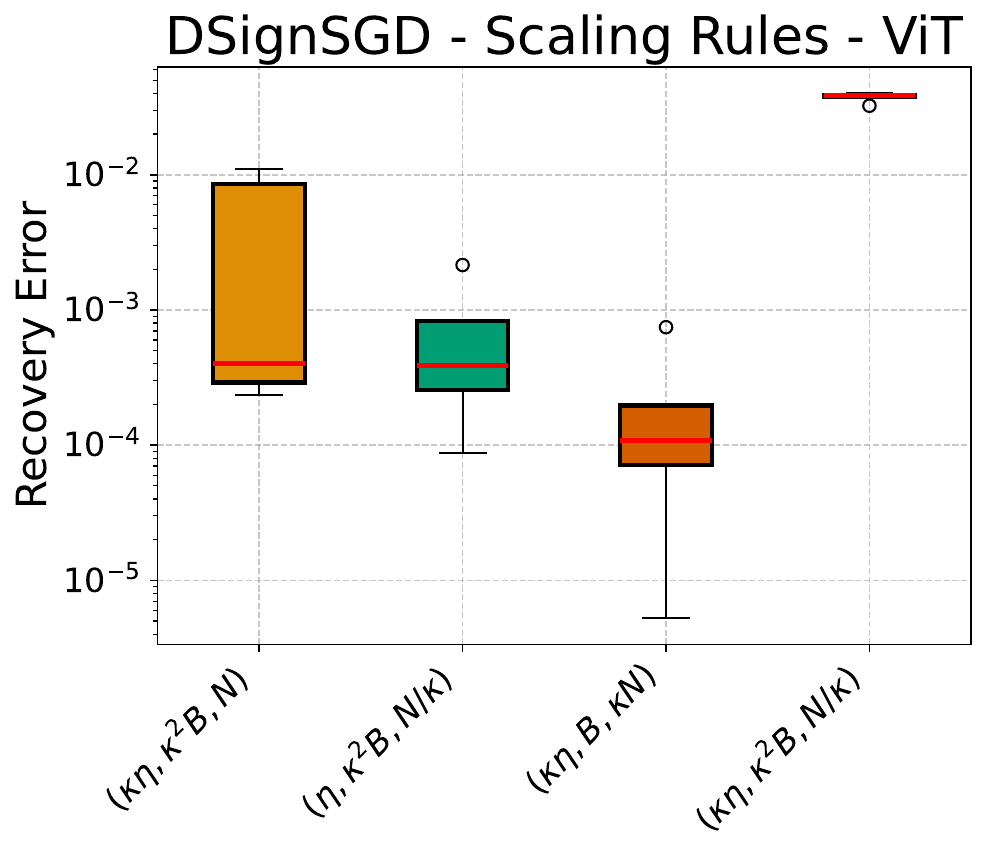} }}
    \subfloat{{\includegraphics[width=0.49\linewidth]{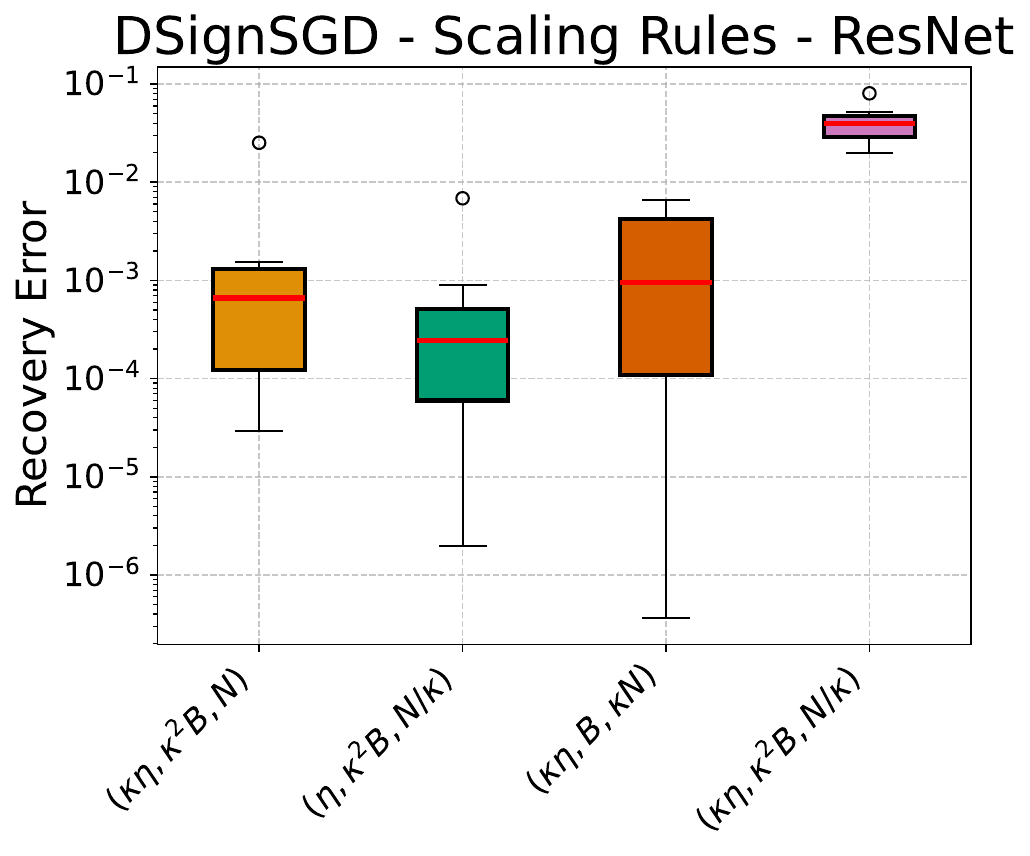} }} \\
    \caption{Box plot of the error between the last iterate of DSignSGD's base run and the runs with the different combinations of hyperparameters: Those runs that follow our Scaling Laws achieve a much smaller error than those that do not.}
    \label{dcsgd:fig:Boxplot_DSignSGD}%
\end{figure}

\paragraph{Transformer on MNIST \citep{deng2012mnist}.} This paragraph refers to the \textit{left} of Figure~\ref{dcsgd:fig:DSignSGD_ScalLaw}. The ViT is the same as described above. In this experiment, we run DSignSGD with some hyperparameters $(\eta, B, N)$. Then, we need to verify the scaling laws in Proposition~\ref{dcsgd:prop:DSignSGD_ScalingLaws_Main}, meaning that we run DSignSGD with hyperparameters that follow the rules reported there and confirm that they indeed preserve the performance. Then, we also run it with a combination that does not do so and indeed it does not preserve them. In all our experiments, we calculate the full gradient and inject it with Gaussian noise $Z \sim \mathcal{N}(0, \sigma^2 I_d)$ where $\sigma=0.2$ which corresponds to $B=1$. The learning rate is $\eta=0.01$ for $1000$ epochs and the number of clients is $N=4$. Since they follow our scaling laws, DSignSGD($\kappa \eta, \kappa^2 B, N$), DSignSGD($\kappa \eta, B, \kappa N$), and DSignSGD($ \eta, \kappa^2 B, N/\kappa$) with $\kappa=2$ indeed preserve the performance of DSignSGD($ \eta, B, N$), while DSignSGD($\kappa \eta, \kappa^2 B, N/\kappa$) does not. See Figure~\ref{dcsgd:fig:Boxplot_DSignSGD} for a boxplot comparing the errors at the last iterate: Clearly, those hyperparameter combinations that do not follow our prescriptions behave much differently than the base run than those that do follow our rules. Results are averaged over $5$ runs.

\paragraph{ResNet on CIFAR-10 \citep{krizhevsky2009learning}.} This paragraph refers to the \textit{left} of Figure~\ref{dcsgd:fig:DSignSGD_ScalLaw}. The ResNet is the same as we described above. In this experiment, we run DSignSGD with some hyperparameters $(\eta, B, N)$. Then, we need to verify the scaling laws in Proposition~\ref{dcsgd:prop:DSignSGD_ScalingLaws_Main}, meaning that we run DSignSGD with hyperparameters that follow the rules reported there and confirm that they indeed preserve the performance. Then, we also run it with a combination that does not do so and indeed it does not preserve them. In all our experiments, we calculate the full gradient and inject it with Gaussian noise $Z \sim \mathcal{N}(0, \sigma^2 I_d)$ where $\sigma=1$ which corresponds to $B=1$. The learning rate is $\eta=0.01$ for $2000$ epochs and the number of clients is $N=4$. Since they follow our scaling laws, DSignSGD($\kappa \eta, \kappa^2 B, N$), DSignSGD($\kappa \eta, B, \kappa N$), and DSignSGD($ \eta, \kappa^2 B, N/\kappa$) with $\kappa=2$ indeed preserve the performance of DSignSGD($ \eta, B, N$), while DSignSGD($\kappa \eta, \kappa^2 B, N/\kappa$) does not. See Figure~\ref{dcsgd:fig:Boxplot_DSignSGD} for a boxplot comparing the errors at the last iterate: Clearly, those hyperparameter combinations that do not follow our prescriptions behave much differently than the base run than those that do follow our rules. Results are averaged over $10$ runs.

\subsection{Heavy Tailed and Large Noise (Figure~\ref{dcsgd:fig:ComparisonLargeNoise_ViT})}
The ViT is the same as above for each sub-figure.

\paragraph{DCSGD - Heavy-Tailed Noise.} We train the ViT with DCSGD with Rand-$k$ where $k=100000$ out of $d=133930$, $\eta=0.01$ for $1000$ epochs, and as we inject noise distributed as a Student's t with scale $\Sigma = \sigma^2 I_d$ and $\nu \in \{1,2,3,8,64,\infty\}$, and $N=3$. Even if the scale is small ($\sigma^2=10^{-8}$): 1)  When $\nu=1$, the optimizer diverges; 2) When $\nu=2$, the loss is non-stationary; 3) The larger $\nu$, the more stable and optimal the loss. This confirms that indeed DCSGD cannot handle heavy-tailed noise. Results are averaged over $3$ runs.

\paragraph{DCSGD - Large Noise.} We train the ViT with DCSGD with Rand-$k$ where $k=100000$ out of $d=133930$, $\eta=0.01$ for $5000$ epochs, and as we inject noise distributed as a Gaussian with covariance matrix $\sigma^2 \in \{10^{-8}, 10^{-6}, 10^{-4}, 10^{-2}, 10^{-1}, 10^{0}\}$, and $N=3$. As the variance increases, the optimizer diverges more and more: This confirms that indeed DCSGD cannot handle large noise as its loss level scales quadratically in the noise level. Results are averaged over $3$ runs.

\paragraph{DSignSGD - Heavy-Tailed Noise.} We train the ViT with DSignSGD as we inject noise distributed as a Student's t with scale $\Sigma = \sigma^2 I_d$ and $\nu \in \{1,2,3,8,64,\infty \}$, and $N=3$, $\eta =0.01$ for $1000$ epochs. Even if the scale is large $(\sigma^2=1)$ and the noise is of unbounded expected value, DSignSGD never diverges. Of course, heavier tails imply larger loss: This confirms that indeed DSignSGD can handle heavy-tailed noise. Results are averaged over $3$ runs.

\paragraph{DSignSGD - Large Noise.} We train the ViT with DSignSGD as we inject noise distributed as a Gaussian with covariance matrix $\Sigma = \sigma^2 I_d$ and $\sigma^2 \in \{10^{-8}, 10^{-6}, 10^{-4}, 10^{-2}, 10^{-1}, 10^{0} \}$, and $N=3$, $\eta =0.01$ for $8000$ epochs. As the variance increases, the optimizer never diverges: This confirms that indeed DSignSGD can handle large noise as its loss level scales linearly in the noise level. Results are averaged over $3$ runs.

\begin{figure*}%
    \hspace{-0.1cm}
    \subfloat{{\includegraphics[width=0.245\linewidth]{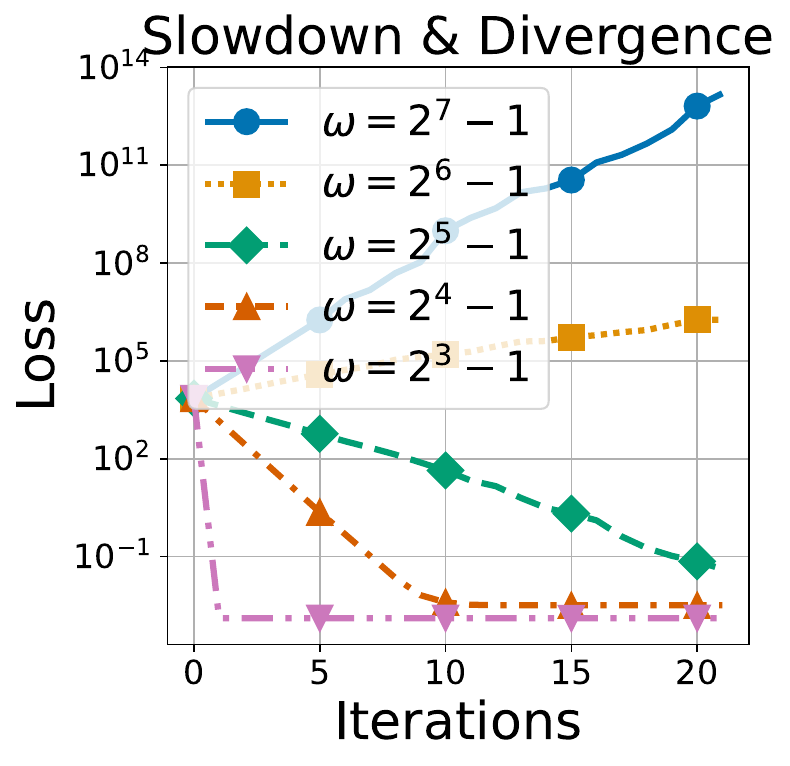} }}%
    \subfloat{{\includegraphics[width=0.27\linewidth]{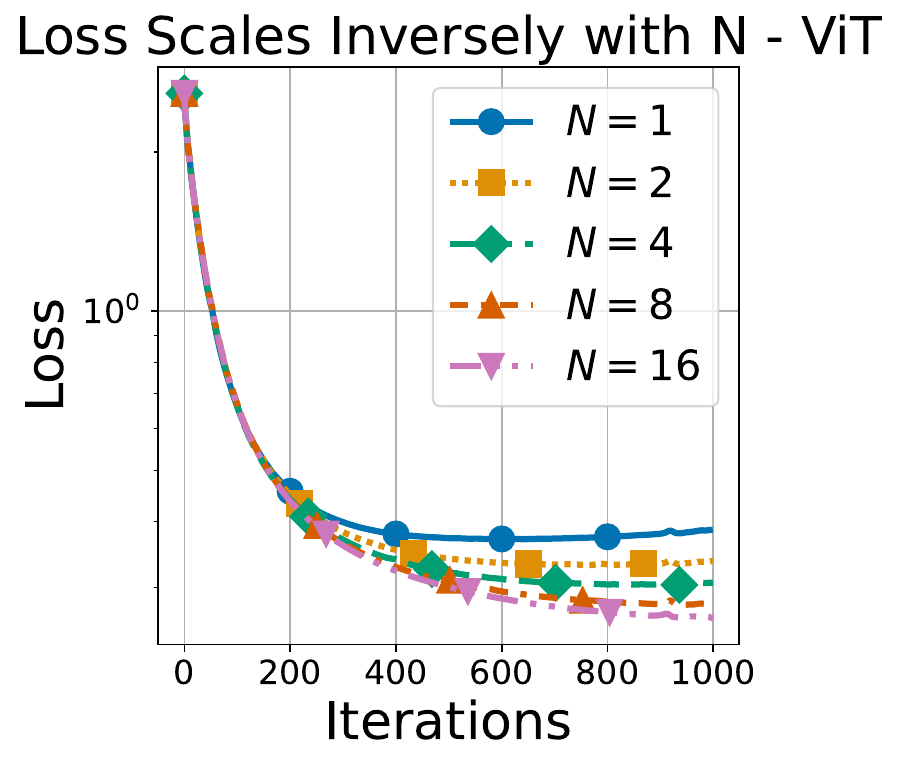} }}
    \subfloat{{\includegraphics[width=0.46\linewidth]{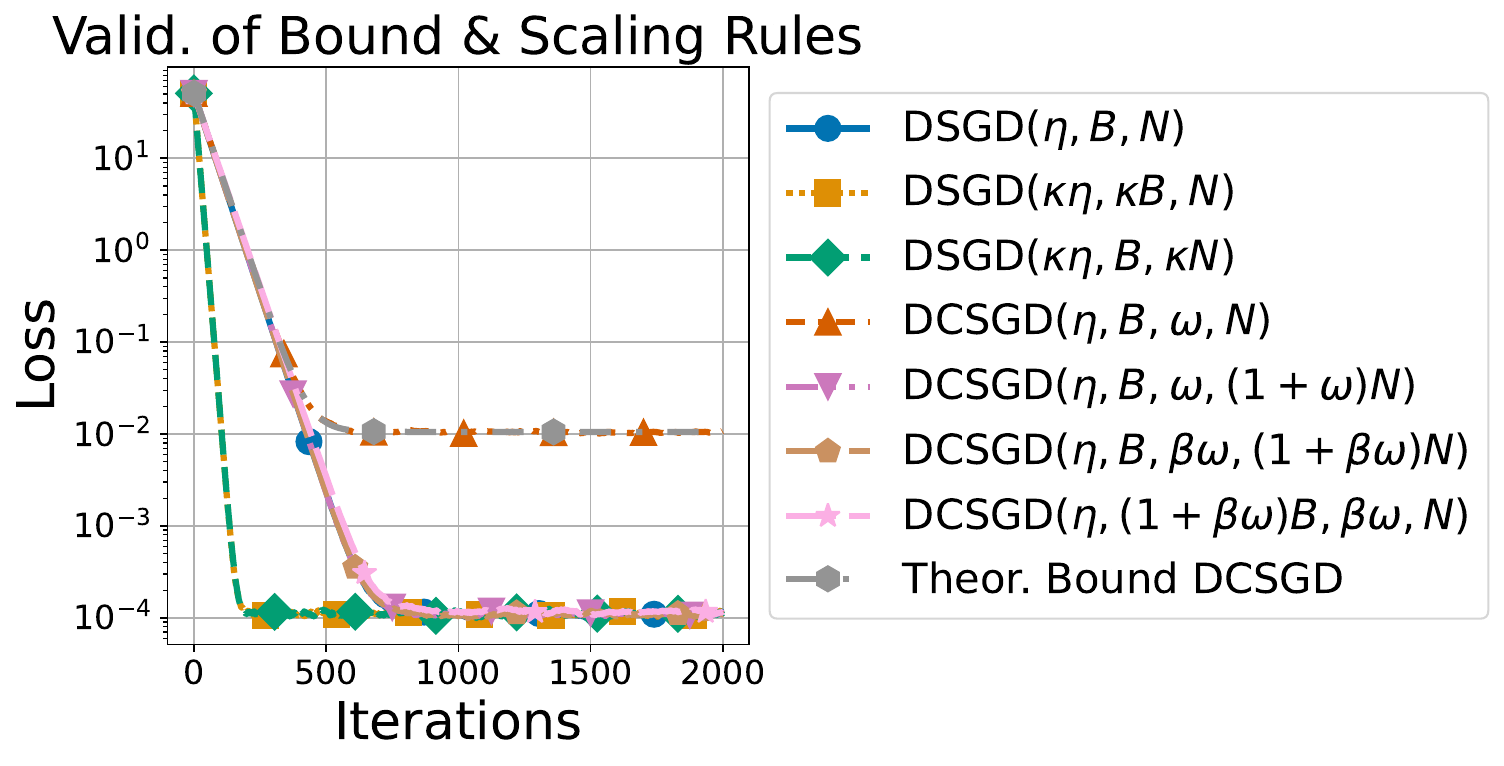} }}
    \caption{As per Theorem~\ref{dcsgd:thm:DCSGD_Convergence}: More compression implies slowdown, up to possible divergence (Left); As per Theorem~\ref{dcsgd:thm:DCSGD_Convergence}, more clients imply more optimality (Center); Validation of Bound and Scaling Laws: i) The bound derived in Theorem~\ref{dcsgd:thm:DCSGD_Convergence} matches the experimental loss of DCSGD$(\eta, B, \omega, N)$; ii) Consistently with Proposition~\ref{dcsgd:prop:DSGD_ScalingLaws}, DSGD$(\kappa\eta, \kappa B, N)$ recovers the asymptotic behavior of DSGD$(\eta, B, N)$; iii) DCSGD run with hyperparameters that follow Proposition~\ref{dcsgd:prop:DCSGD_RecoverLaws_Main} do recover the asymptotic performance of DSGD; iv) DCSGD$(\kappa \eta, \kappa B, \omega, N)$ fails to do so as it does not follow them (Right);
    }%
    \label{dcsgd:fig:DCSGD_Insights_App}%
\end{figure*}

\subsection{DCSGD - Divergence, Bound, and Linear Speedup (Figure~\ref{dcsgd:fig:DCSGD_Insights_App})}

\paragraph{Divergence.} We optimize the function $f(x) = \frac{x^{\top} H x}{2}$ where $H = \diag(100 I_{128})$. We run DCSGD with Rand-$k$ for $25$ epochs as we calculate the full gradient and inject it with Gaussian noise $Z \sim \mathcal{N}(0, \sigma^2 I_d)$ where $\sigma = 0.1$. The learning rate is $\eta =0.01$. As we decrease $k \in \{128,64,32,16,8,4,2,1 \}$, we see that the convergence slows down and reaches a larger and larger asymptotic loss value, up to diverging. Results are averaged over $5000$ runs.

\paragraph{Linear Speedup.} In this paragraph, we describe how we validated the linear speedup of DCSGD on the same ViT as above. We run DCSGD with Rand-$k$ with $k=100000$ as we calculate the full gradient and inject it with Gaussian noise $Z \sim \mathcal{N}(0, \sigma^2 I_d)$ where $\sigma=0.01$, $\eta=0.01$ and $N \in \{1,2,4,8,16 \}$. Averaged over $3$ runs.

\paragraph{Bound.} In this paragraph, we describe how we validated the bound DCSGD as predicted in Theorem~\ref{dcsgd:thm:DCSGD_Convergence}. We run DCSGD with Rand-$k$ for $2000$ epochs as we calculate the full gradient and inject it with Gaussian noise $Z \sim \mathcal{N}(0, \sigma^2 I_d)$ where $\sigma = 0.1$, $\eta=0.01$, $k=2$ and $N=12$ as we optimize function is $f(x) = \frac{x^{\top}H x}{2}$ for $H = I_{100}$. We plot the bounds as per Theorem~\ref{dcsgd:thm:DCSGD_Convergence} and confirm that they indeed match loss as prescribed. Additionally, we also verify the Scaling Laws as per Proposition~\ref{dcsgd:prop:DCSGD_RecoverLaws_Main}.

\begin{figure}%
\subfloat{{\includegraphics[width=0.49\linewidth]{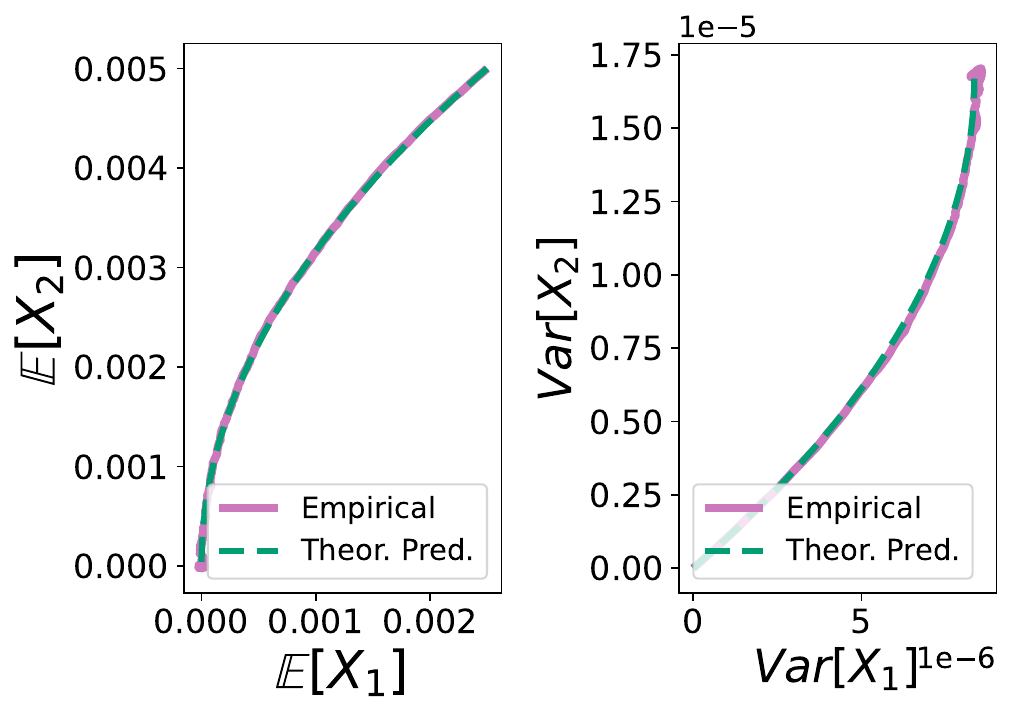} }}
    \subfloat{{\includegraphics[width=0.49\linewidth]{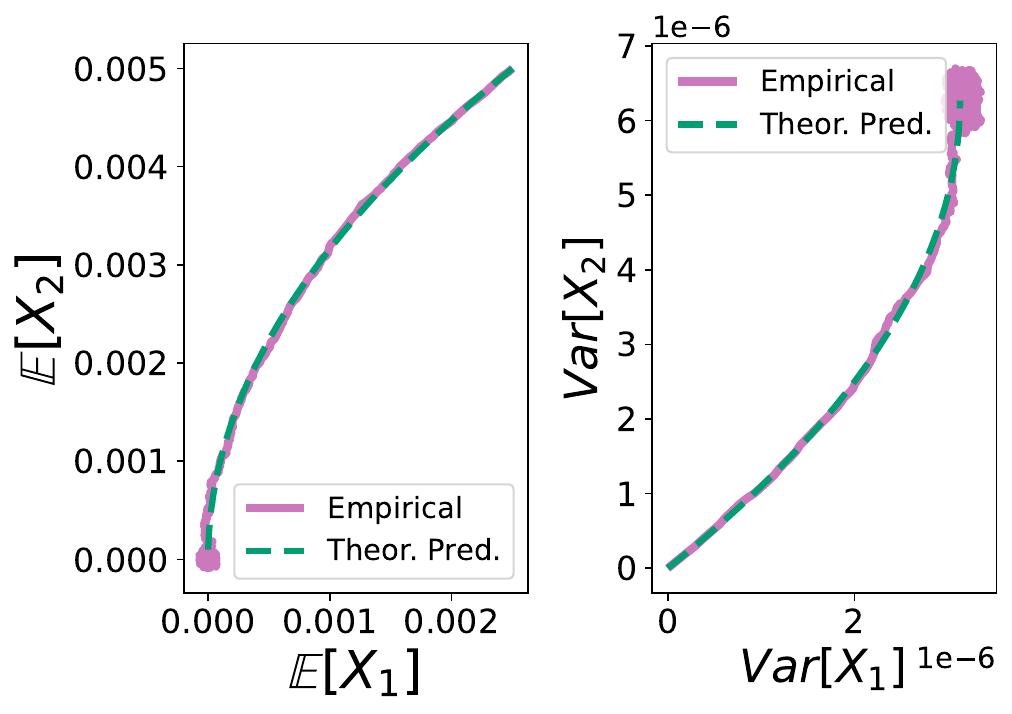} }}
    \caption{Verification of the Stationary Distribution of DCSGD and DSignSGD on a convex quadratic function.}
    \label{dcsgd:fig:StatDistr}%
\end{figure}

\subsection{DCSGD \& DSignSGD - Stationary Distributions (Figure~\ref{dcsgd:fig:StatDistr})}
On the left of Figure~\ref{dcsgd:fig:StatDistr}, we validate the Stationary Distribution of DCSGD run with Rand-$k$ while on the right we do the same for DSignSGD.

\paragraph{DCSGD.} We optimize the function $f(x) = \frac{x^{\top} H x}{2}$ where $H = \diag(2,1,1,1,1,1,1,1,1,1)$. We run DCSGD with Rand-$k$ for $1000$ epochs as we calculate the full gradient and inject it with Gaussian noise $Z \sim \mathcal{N}(0, \sigma^2 I_d)$ where $\sigma = 0.1$. The learning rate is $\eta =0.01$,  $k=3$. We plot the evolution of the average variances with the theoretical predictions of Proposition~\ref{dcsgd:prop:DCSGD_StaDistr_App}: Results are averaged over $50000$ runs. The experimental moments match the theoretical predictions.

\paragraph{DSignSGD.} We optimize the function $f(x) = \frac{x^{\top} H x}{2}$ where $H = \diag(2,1,1,1,1,1,1,1,1,1)$. We run DSignSGD for $10000$ epochs as we calculate the full gradient and inject it with Gaussian noise $Z \sim \mathcal{N}(0, \sigma^2 I_d)$ where $\sigma = 0.1$. The learning rate is $\eta =0.001$. We plot the evolution of the average variances with the theoretical predictions of Proposition~\ref{dcsgd:prop:HSignSGD_StaDistr_App}: Results are averaged over $5000$ runs. The experimental moments match the theoretical predictions.

\begin{figure}%
\subfloat{{\includegraphics[width=0.49\linewidth]{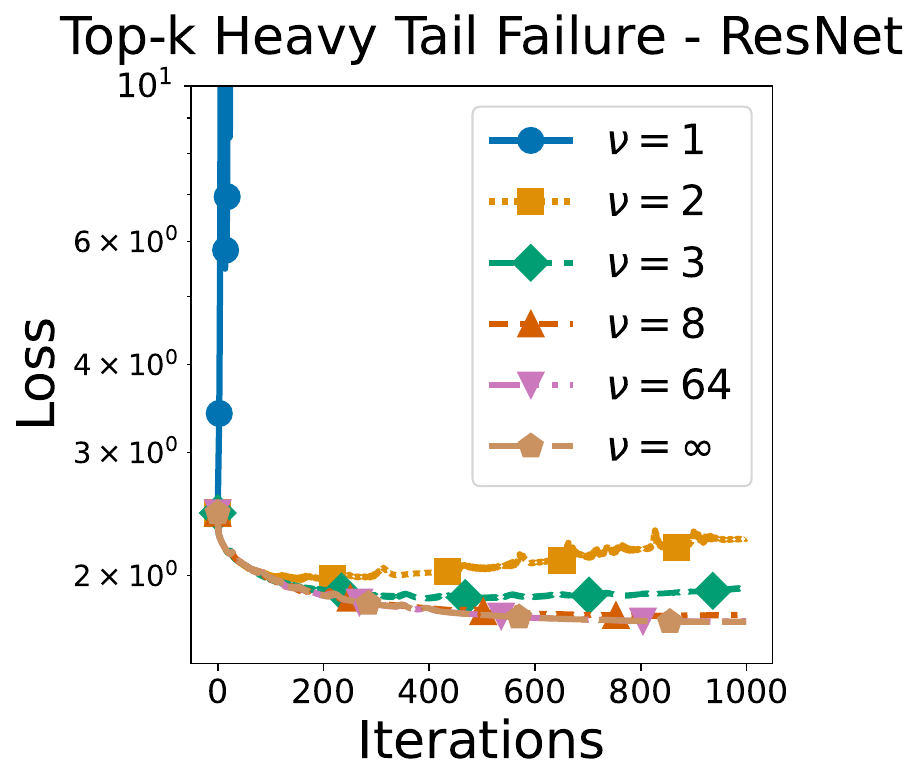} }}
    \subfloat{{\includegraphics[width=0.49\linewidth]{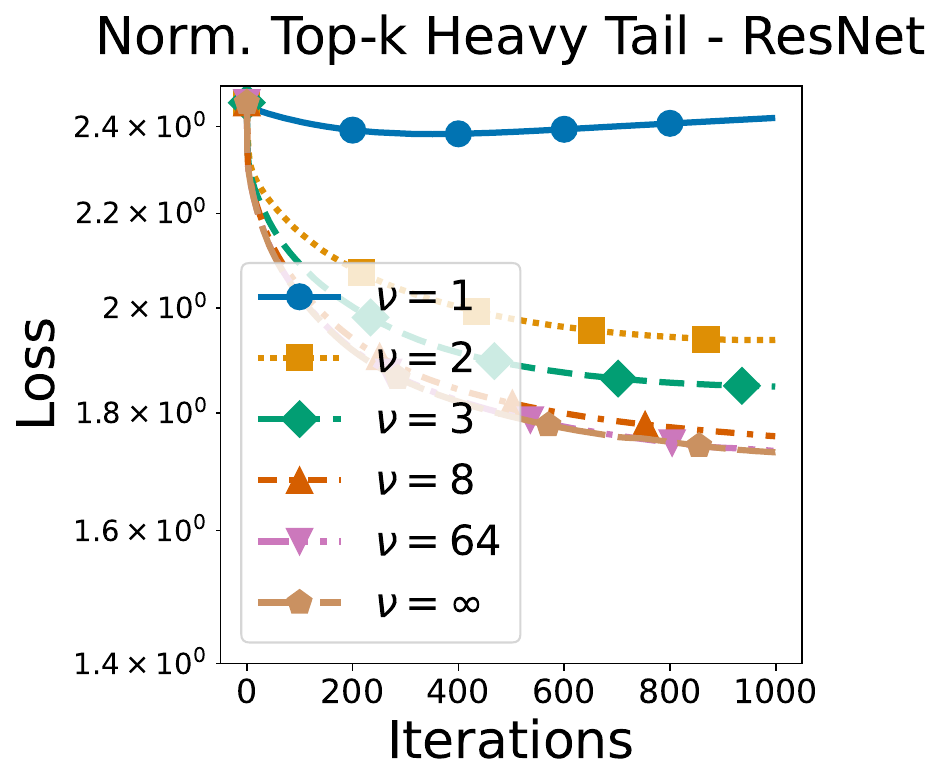} }}
    \caption{On the left, Top-$k$ fails at handling increasingly heavy-tailed noise, while on the right we see that combining Top-$k$ with Normalized SGD is promising.}
    \label{dcsgd:fig:Topk}%
\end{figure}

\subsection{Top-k and its Modification - Resilience to Heavy-Tailed Noise (Figure~\ref{dcsgd:fig:Topk})}

To produce Figure~\ref{dcsgd:fig:Topk}, we train the ResNet above on CIFAR-10. As above, we inject heavy-tailed noise onto the full gradients and observe that Top-$k$ cannot handle such noise. However, using Top-$k$ on top of Normalized SGD seems to mitigate this issue. Therefore, we confirm that sign compression is not the only one that can handle heavy-tailed noise and that there is room to develop alternative optimizers.

\begin{figure}[H]%
    \centering
    \subfloat{{\includegraphics[width=0.49\linewidth]{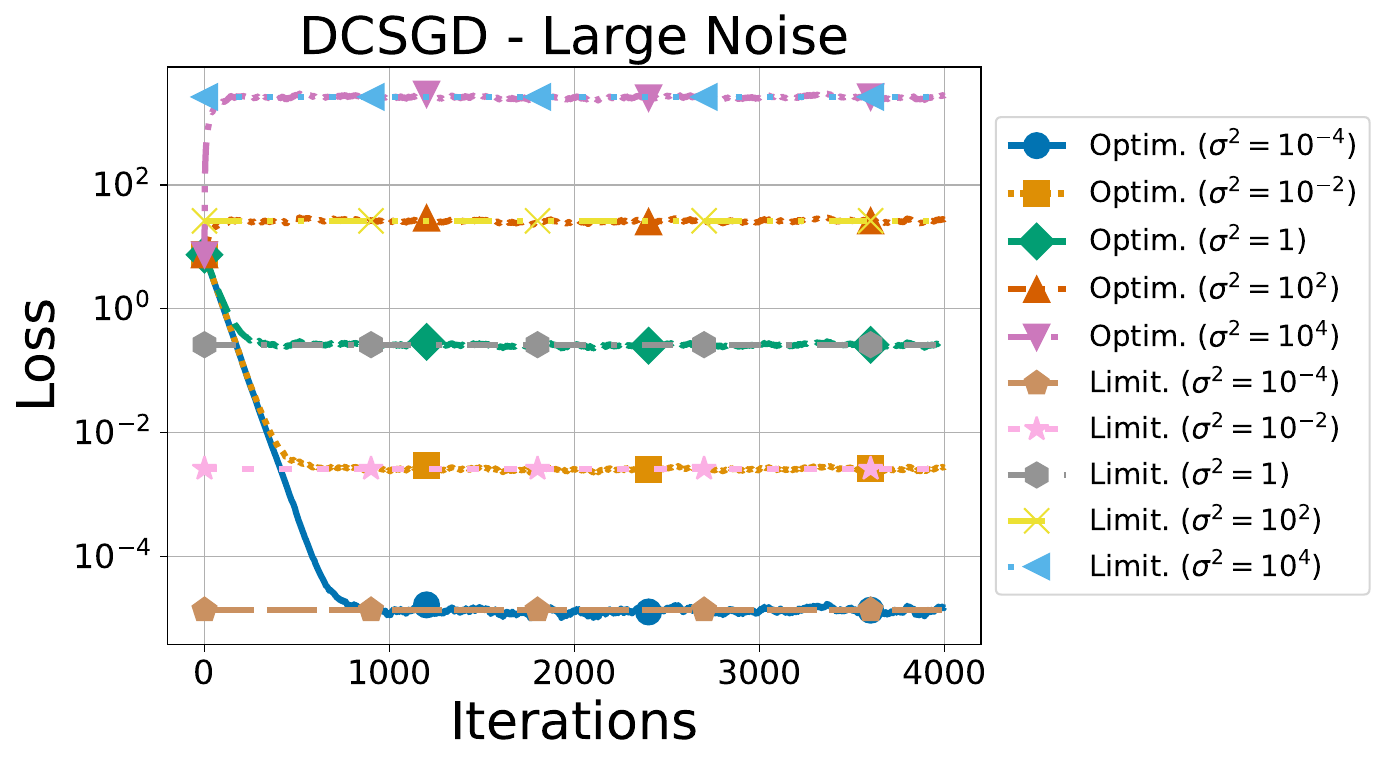} }}%
    \subfloat{{\includegraphics[width=0.49\linewidth]{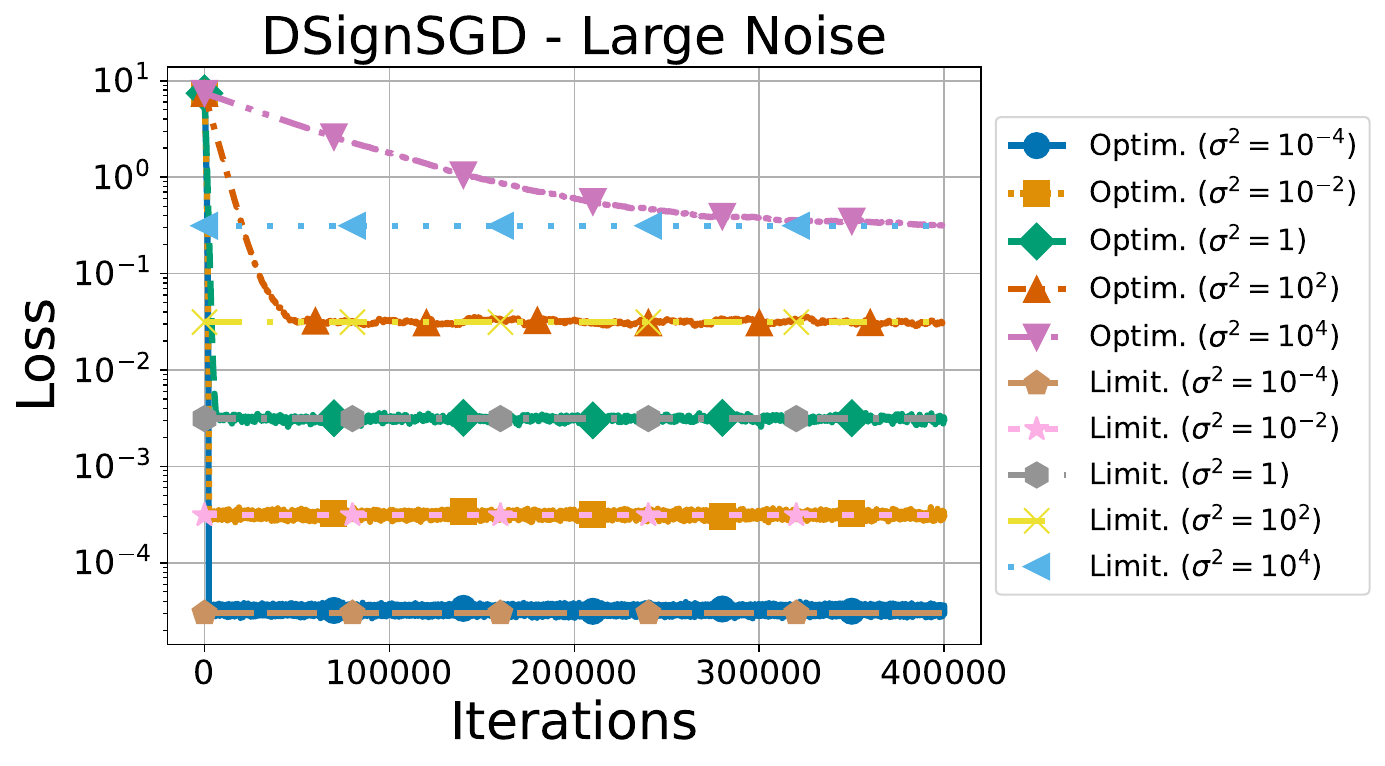} }} \\
    \subfloat{{\includegraphics[width=0.49\linewidth]{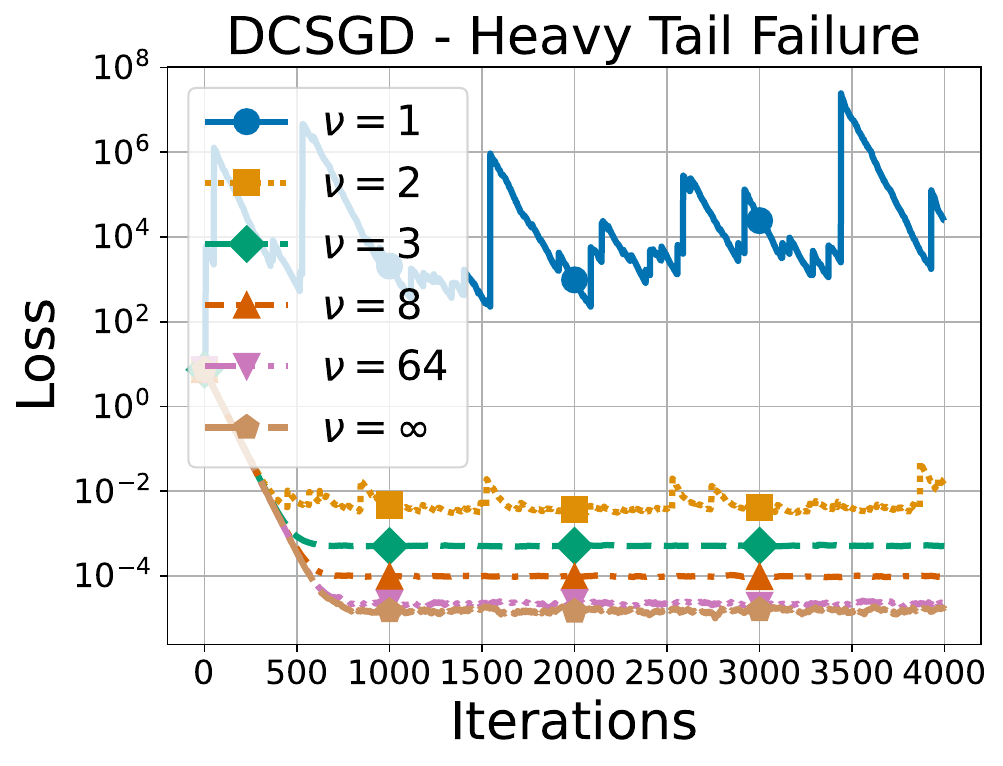} }}
    \subfloat{{\includegraphics[width=0.49\linewidth]{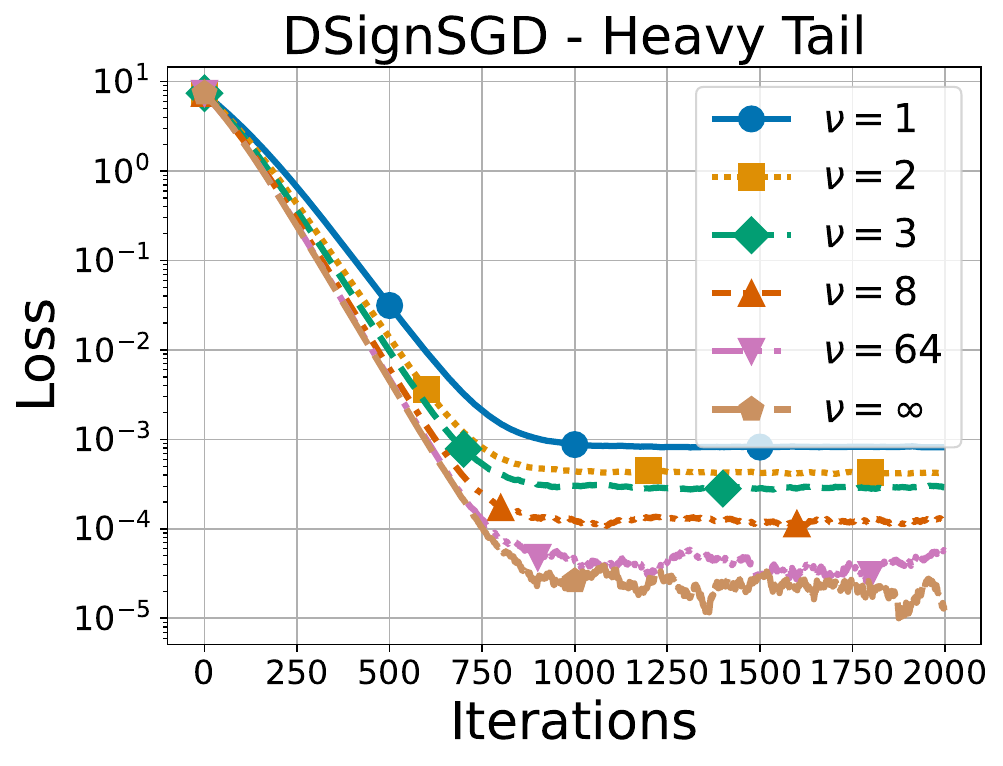} }}
    \caption{DCSGD cannot handle large noise as its asymptotic loss level scales quadratically in the noise level (Top-Left); on the contrary,  DSignSGD can as its level scales linearly in the noise level (Top-Right); DCSGD cannot handle heavy-tailed noise (Bottom-Left) while DSignSGD can (Bottom-Right).}%
    \label{dcsgd:fig:ComparisonLargeNoise_Quadratics}%
\end{figure}

\subsection{Heavy Tailed and Large Noise (Figure~\ref{dcsgd:fig:ComparisonLargeNoise_Quadratics})}

\paragraph{DCSGD - Large Noise - Top-Left.} We optimize the function $f(x) = \frac{x^{\top} H x}{2}$ where $H = I_{10}$ with DCSGD with Rand-$k$ where $k=1$, $\eta=0.01$, and as we inject noise distributed as a Gaussian with covariance matrix $\Sigma = \sigma^2 I_d$ and $\sigma^2 \in \{10^{-4},10^{-2},10^{0},10^{2},10^{4}\}$, and $N=3$. As the variance increases, the optimizer diverges more and more: This confirms that indeed DCSGD cannot handle large noise as its loss level scales quadratically in the noise level. The asymptotic loss level matches that predicted in Theorem~\ref{dcsgd:thm:DCSGD_Convergence}. Results are averaged over $100$ runs.

\paragraph{DSignSGD - Large Noise - Top-Right.} We optimize the function $f(x) = \frac{x^{\top} H x}{2}$ where $H = I_{10}$ with DSignSGD as we inject noise distributed as a Gaussian with covariance matrix $\sigma^2 \in \{10^{-4},10^{-2},10^{0},10^{2},10^{4}\}$, $\eta = 0.001$, and $N=3$. As the variance increases, the optimizer never diverges: This confirms that indeed DSignSGD can handle large noise as its loss level scales linearly in the noise level. The asymptotic loss level matches that predicted in Theorem~\ref{dcsgd:thm:DSignSGD_Convergence}. Results are averaged over $100$ runs.

\paragraph{DCSGD - Heavy-Tailed Noise - Bottom-Left.} We optimize the function $f(x) = \frac{x^{\top} H x}{2}$ where $H = I_{10}$ with DCSGD with Rand-$k$ where $k=1$, $\eta=0.01$, and as we inject noise distributed as a Gaussian with covariance matrix $\Sigma = \sigma^2 I_d$ and $\sigma=0.1$, $\nu \in \{1,2,3,8,64,\infty \}$, and $N=3$. Even if the scale is small: 1)  When $\nu=1$, the optimizer diverges; 2) When $\nu=2$, the loss is non-stationary; 3) The larger $\nu$, the more stable and optimal the loss. This confirms that indeed DCSGD cannot handle heavy-tailed noise. Results are averaged over $100$ runs.

\paragraph{DSignSGD - Heavy-Tailed Noise - bottom-right.} We optimize the function $f(x) = \frac{x^{\top} H x}{2}$ where $H = I_{10}$ with DSignSGD as we inject noise distributed as a Student's t with scale $\Sigma = \sigma^2 I_d$ and $\nu \in \{1,2,3,8,64,\infty \}$, and $N=3$. Even if the scale is large ($\sigma=1)$ noise is of unbounded expected value, DSignSGD never diverges. Of course, heavier tails imply larger loss: This confirms that indeed DSignSGD can handle heavy-tailed noise. Results are averaged over $100$ runs.

\section{Scaling Law Validation - GPT-2}\label{dcsgd:ScalingRulesGPT2}

This experiment aims to validate some of the scaling laws derived for DCSGD (see Table~\ref{dcsgd:tab:DCSGD_ScalingLaws} related to Proposition~\ref{dcsgd:prop:DCSGD_RecoverLaws_Main}) and DSignSGD (see Proposition~\ref{dcsgd:prop:DSignSGD_ScalingLaws_Main}) using a GPT-2-like model. To be precise, in these experiments, we fix a \textit{base run} optimizer: Optimizer$(\mathcal{H})$, where $\mathcal{H}$ is a configuration of hyperparameters (e.g., the learning rate $\eta$, the batch size $B$, or the number of clients $N$, i.e., GPUs). Then, we run the same optimizer with other hyperparameter configurations $(\tilde{\mathcal{H}})$. We verify that hyperparameter configurations $(\tilde{\mathcal{H}})$ that satisfy the functional relationships prescribed by our propositions achieve a performance much closer to the base run $(\mathcal{H})$ than those configurations that violate such prescriptions. This demonstrates that when adjustments to hyperparameters are necessary to accommodate new scenarios, one can follow our scaling laws to preserve the performance of DSignSGD/DCSGD without needing to repeat the fine-tuning process. For example, one might desire larger batch sizes to fully utilize newly available larger GPUs, or face a reduction in available GPUs due to budget cuts. We highlight that, in general, scaling laws are not meant to be exact prescriptions, but rather to give a principled approach to reduce the hyperparameter search space.

\subsection{Model Architecture and Dataset} 

The model architecture is provided in the popular GitHub repository nanoGPT by Andrej Karpathy: All details can, of course, be found on the repository --- We used the smallest configuration with 124M parameters. Regarding the dataset, we train our models on the FineWeb-Edu dataset. To do so, we minimize the \textit{Cross-entropy} loss for $10,000$ iterations. Note that we use no learning rate schedulers, as we do not aim for optimal performance but rather for clear and fair experimental validation of our theoretical insights. We encourage future work to explore the validity of our theory in larger and more realistic settings.

\begin{figure}[H]
    \centering
    \includegraphics[width=0.49\linewidth]{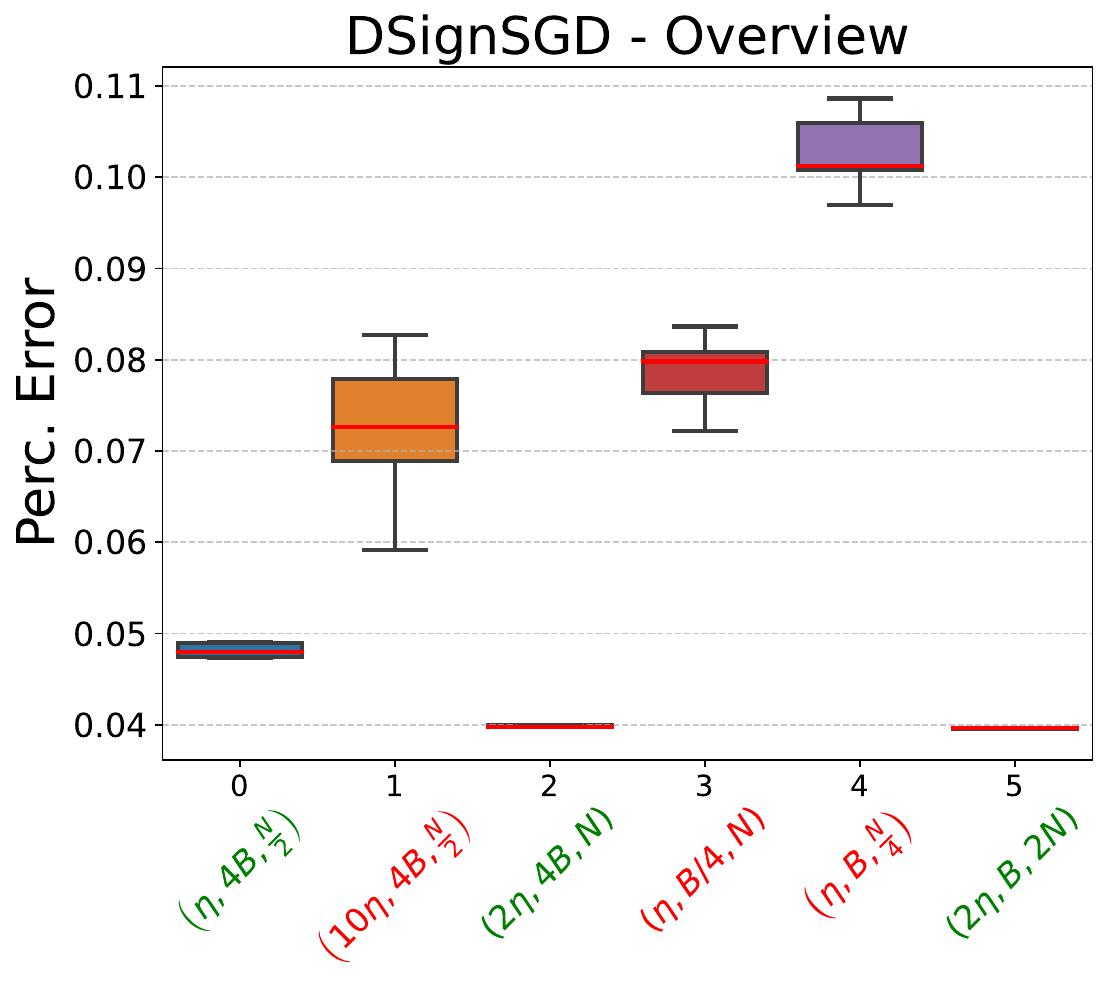}
    \caption{Boxplots of errors: Validation of Scaling Laws for DSignSGD on a 124M GPT-2 model.}
    \label{dcsgd:fig:DSignSGD_GPT}
\end{figure}

\subsubsection{DSignSGD - (Figure~\ref{dcsgd:fig:DSignSGD_GPT})}

In this experiment, we fix the ``\textbf{base run}'' optimizer DSignSGD$(\eta, B, N)$ by selecting $\eta=0.001$, $B=4$, and $N=4$. We selected $6$ different hyperparameter configurations: $3$ that satisfy our scaling laws and $3$ that do not. We ran each configuration $5$ times and computed the average absolute percentage error of the last $100$ iterations with respect to the ``\textbf{base run}''. Figure~\ref{dcsgd:fig:DSignSGD_GPT} shows the boxplots of these errors, and one can see that configurations that satisfy our scaling laws (marked in green in the figure) achieve a significantly lower error compared to those that do not follow them (marked in red).

\begin{figure}[H]
    \centering
    \subfloat{{\includegraphics[width=0.49\linewidth]{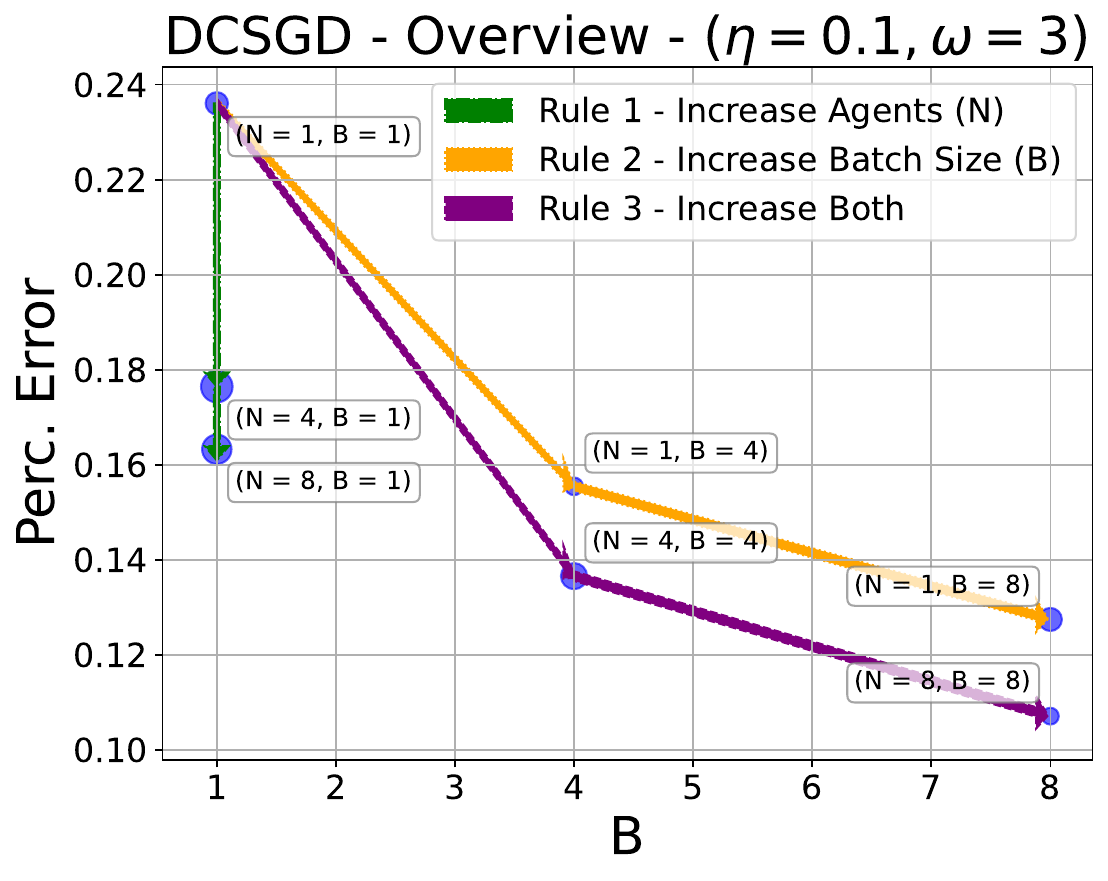} }}
    \subfloat{{\includegraphics[width=0.49\linewidth]{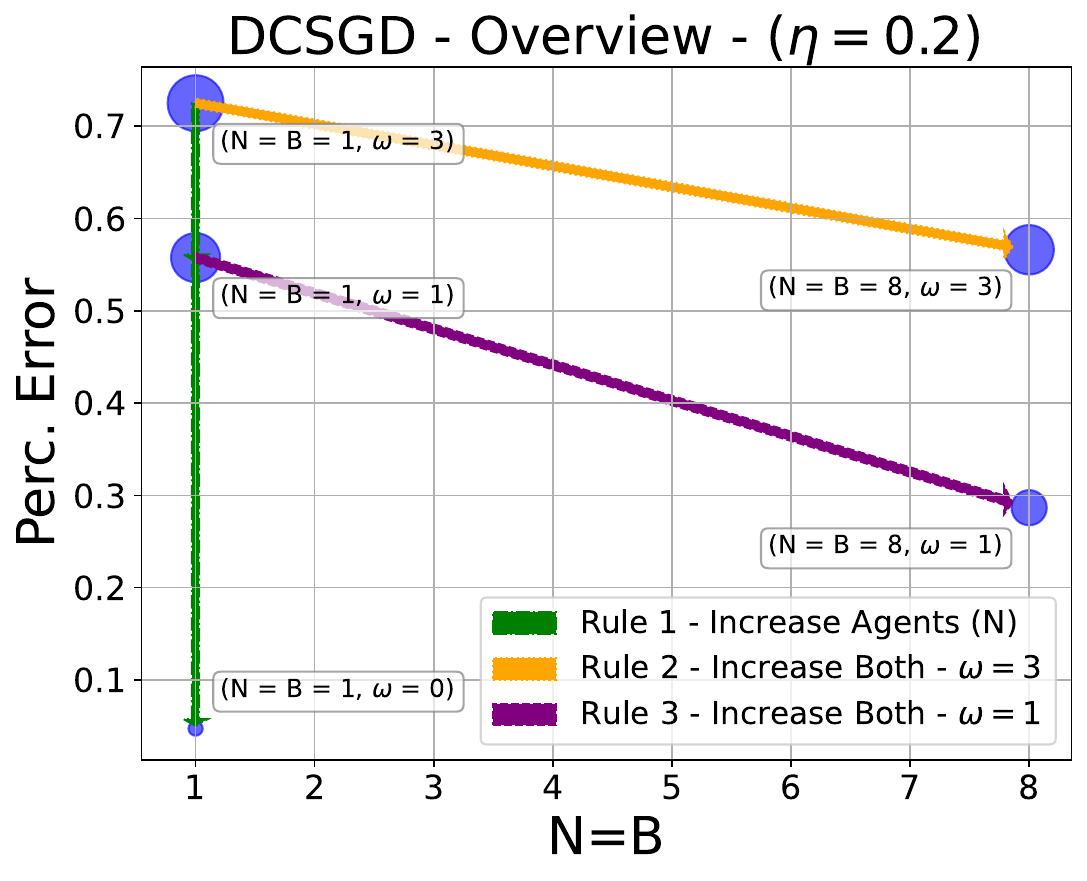} }}
    \caption{Validation of Scaling Laws for DCSGD on a 124M GPT-2 model.}
    \label{dcsgd:fig:DCSGD_GPT}
\end{figure}

\subsubsection{DCSGD - (Figure~\ref{dcsgd:fig:DCSGD_GPT})}

In this experiment, we replicate the effort above by optimizing the model with DSGD$(\eta, B, N)$ as a ``\textbf{base run}'' (i.e., no compression). We select $\eta=0.1$ and $B=N=1$. Then, we run DCSGD with the Rand-$k$ compressor; in this case, the compression factor $\omega$ is equal to $\frac{d}{k}$, where $d$ is the total number of trainable parameters and $k$ is the number of parameters that at each iteration are randomly selected to be trained --- The remaining $d-k$ are left unchanged for that iteration. We simulated $12$ different configurations and computed the average absolute percentage error of the last $100$ iterations with respect to the ``\textbf{base run}''. Since Table~\ref{dcsgd:tab:DCSGD_ScalingLaws} contains many more rules than DSignSGD, we opt for a different style of visualization that showcases the validity of multiple rules simultaneously. Since we had to simulate many more configurations, we only ran each configuration $3$ times.

Left of Figure~\ref{dcsgd:fig:DCSGD_GPT}: In this figure, we show that: 1) For fixed ($\eta, B, \omega$), increasing the number of clients $N$ helps mitigate the performance loss due to compression (Rule 1 in green); 2) For fixed ($\eta, N, \omega$), increasing the batch size $B$ helps mitigate the performance loss due to compression (Rule 2 in orange); 3) Combining these two rules is even better (Rule 3).

Right of Figure~\ref{dcsgd:fig:DCSGD_GPT}: In this figure, we ran DCSGD while doubling the learning rate ($\eta=0.2)$, thereby combining the effects of compression and increased learning rate on performance. Once again, we observe that increasing compression leads to worse performance, even more so when the learning rate has doubled. However, in accordance with our scaling laws, for any compression level, increasing $N$ and $B$ helps mitigate the performance loss.

\chapter[Appendix for Chapter~\ref{chap:l0l1}: \texorpdfstring{$(L_0,L_1)$}{(L0,L1)}-Smoothness]{Appendix for Chapter~\ref{chap:l0l1}: \texorpdfstring{$(L_0,L_1)$}{(L0,L1)}-Smoothness}
\label{app:l0l1}

\section{Theoretical Framework}
\label{l0l1:sec:Asde}

The weak-approximation machinery used in this appendix is centralized in Appendix~\ref{app:weak_approximation_framework}: the polynomial-growth $\bigO(\eta^p)$ convention is stated in Eq.~\ref{app:eq:polynomial_growth_big_o}, the one-step moment expansion for small-noise SDEs is Lemma~\ref{app:lem:small_noise_sde_moments}, and the local-to-global weak-approximation theorem is Theorem~\ref{app:thm:milstein_moment_matching}.

\section{New ODEs and SDEs for GD and SGD}\label{l0l1:sec:new_models}

\subsection{Comparison With Discrete-Time Analysis}
In this section, we closely compare the dynamics of the loss function in discrete-time with that in continuous time as prescribed by the ODEs of GD. Consider GD with constant stepsize $\eta > 0$:
\begin{equation}
    x_{t+1} = x_t - \eta \nabla f(x_t).
\end{equation}

Using a second-order Taylor expansion around $x_t$ gives
\begin{equation}
    f(x_{t+1}) - f(x_t)
    = -\eta \|\nabla f(x_t)\|^2
    + \textcolor{purple}{\tfrac{\eta^2}{2}\nabla f(x_t)^\top \nabla^2 f(x_t)\, \nabla f(x_t)}
    + O_{x_t}(\eta^3).
\end{equation}
and therefore the normalized one-step loss drift (the discrete-time generator applied to $f$)
\begin{equation}\label{l0l1:eq:loss_discr_App}
    \frac{f(x_{t+1}) - f(x_t)}{\eta}
    = - \|\nabla f(x_t)\|^2
    + \textcolor{purple}{\tfrac{\eta}{2}\nabla f(x_t)^\top \nabla^2 f(x_t)\, \nabla f(x_t)}
    + O_{x_t}(\eta^2).
\end{equation}
Here, $O_{x_t}(\eta^r)$ denotes a term bounded by $C(x_t)\eta^r$ for small enough $\eta$, with $C(x_t)$ independent of $\eta$.

\noindent\textit{Remark (generator vs.\ finite increment).} Eq.~\ref{l0l1:eq:loss_discr_App} compares the \emph{discrete-time generator} of GD applied to $f$ (a difference quotient) with the continuous-time drift $\frac{d}{dt}f(X_t)$. Matching the finite increment $f(X_{t+\eta})-f(X_t)$ would instead introduce additional $\ddot f$ terms and corresponds to classical modified-equation analysis; this is \emph{not} the notion of matching we use in this chapter.

However, the first-order ODE of GD implies that
\begin{equation}
    d f(X_t) = - \lVert \nabla f(X_t) \rVert_2^2 dt.
\end{equation}
We immediately notice that this continuous-time loss drift is completely missing the $\bigO(\eta)$ correction highlighted in \textcolor{purple}{purple} color in Eq.~\ref{l0l1:eq:loss_discr_App}. The natural step is to shift to the second-order ODE, which implies that
\begin{equation}
    d f(X_t) = - \lVert \nabla f(X_t) \rVert_2^2 dt  \textcolor{emphgreen}{\scalebox{1.1}{$\boldsymbol{-}$}}      \textcolor{purple}{\tfrac{\eta}{2} \nabla f(X_t)^{\top}\nabla^2 f(X_t) \nabla f(X_t) dt}.
\end{equation}

While this ODE of the loss does incorporate some second-order information highlighted in \textcolor{purple}{purple color}, we notice that its \textcolor{emphgreen}{sign} is flipped with respect to the discrete-time loss drift in Eq.~\ref{l0l1:eq:loss_discr_App}. This flipped sign is exactly the factor responsible for the failures of this second-order ODE.

\textbf{Deriving a New Model: An Ansatz Approach.} Therefore, we understand that choosing the right model is critical to capture the aspects of the dynamics under analysis. Inspired by a classic approach in mathematical physics, we propose an ansatz for an ODE of the iterates of GD and look for one that models the loss dynamics more closely. For a real number $\alpha$, we propose:
\begin{equation}\label{l0l1:eq:ansatz_App}
    dX_t = - \nabla f(X_t) dt + \alpha\eta\nabla^2 f(X_t) \nabla f(X_t) dt,
\end{equation}
which implies that the loss dynamics is driven by
\begin{equation}
    df(X_t) = - \lVert\nabla f(X_t)\rVert_2^2 dt  + \alpha\eta \nabla f(X_t)^{\top}\nabla^2 f(X_t) \nabla f(X_t) dt,
\end{equation}
Matching the induced loss drift with the discrete-time generator expansion in Eq.~\ref{l0l1:eq:loss_discr_App} (i.e., comparing $\frac{d}{dt}f(X_t)$ with $\frac{f(x_{t+1})-f(x_t)}{\eta}$ up to $\bigO(\eta)$) suggests choosing $\alpha = \frac{1}{2}$, which recovers the exact quadratic stability threshold. Therefore, we obtain
\begin{equation}\label{l0l1:eq:our_ode_App}
    dX_t = - \nabla f(X_t) dt + \frac{\eta}{2}\nabla^2 f(X_t) \nabla f(X_t) dt,
\end{equation}
is our new candidate ODE for GD.
\subsection{New Models}
First, we define two new models for GD and SGD. Then, we introduce a technical lemma and proceed to prove that our new models are \textbf{first}-order models for (S)GD.

\begin{definition}\label{l0l1:def:new_sde}
Based on the discussion above, we define the new ODE model for GD:
\begin{equation}
    d X_t = -\nabla f(X_t) dt  \textcolor{orange}{\scalebox{1.1}{$\boldsymbol{+}$}}\tfrac{\eta}{2} \nabla^2 f(X_t) \nabla f(X_t) dt, \label{l0l1:eq:gd_ode} \end{equation}
and the new SDE model for SGD:
\begin{equation}
    d X_t= -\nabla f(X_t) dt  \textcolor{orange}{\scalebox{1.1}{$\boldsymbol{+}$}} \tfrac{\eta}{2} \nabla^2 f(X_t) \nabla f(X_t) dt
    + \sqrt{\eta}\sqrt{\Sigma(X_t)} d W_t. \label{l0l1:eq:sgd_sde}
\end{equation}

\end{definition}
\begin{remark}\label{l0l1:rem:NewModels}
    Notice that, contrary to the second-order ODE and SDE from the literature (i.e., the classical modified-equation models), our stability-corrected models place a $\textcolor{orange}{\scalebox{1.1}{$\boldsymbol{+}$}}$ rather than a $\textcolor{emphgreen}{\scalebox{1.1}{$\boldsymbol{-}$}}$ in front of the $\tfrac{\eta}{2} \nabla^2 f(X_t) \nabla f(X_t)$ correction. This sign choice is deliberate: it matches the discrete-time generator expansion of the loss and, in particular, recovers the exact quadratic stepsize stability threshold. Matching the finite increment $f(X_{t+\eta})-f(X_t)$ instead leads back to the classical modified equation with the opposite sign; this is not our objective here.
\end{remark}

\begin{theorem}
Under the dynamics $\dot{x} = F(x)$ such that $F\in C^3(\mathbb{R})$, fix $t$. One has the expansion
    \[
x(t+\eta) = x + \eta F + \frac{\eta^2}{2} F'F + \frac{\eta^3}{6}\big(F'' F^2 + (F')^2 F\big) + O(\eta^4),
\]
where all derivatives of $F$ are with respect to $x$, evaluated at $x(t)$.
\end{theorem}

\begin{proof}
By Taylor's theorem about $t$,
\[
x(t+\eta) = x(t) + \eta x'(t) + \frac{\eta^2}{2}x''(t) + \frac{\eta^3}{6}x'''(t) + O(\eta^4).
\]
Note that:
\[
x'(t)=F(x(t)),\quad x''(t)=F'(x(t))F(x(t)),\quad x'''(t)= F''(x(t))F(x(t))^2 + \big(F'(x(t))\big)^2F(x(t)).
\]
\end{proof}

\begin{theorem}[ODE approximations of Gradient Descent]\label{l0l1:thm:gd_ode}
Consider gradient descent (GD) with constant stepsize $\eta > 0$. The following ODEs are all weak approximations of GD:
\begin{enumerate}
    \item The \textit{first-order} approximation from the literature:
    \begin{equation}\label{l0l1:eq:SGD_FO_App}
        d X_t = - \nabla f(X_t)\, dt.
    \end{equation}
    \item The \textit{second-order} approximation from the literature:
    \begin{equation}\label{l0l1:eq:SGD_SO_App}
        d X_t = - \nabla f(X_t)\, dt
        - \frac{\eta}{2}\,\nabla^2 f(X_t)\, \nabla f(X_t)\, dt.
    \end{equation}
    \item Our newly proposed \textit{first-order} approximation:
    \begin{equation}\label{l0l1:eq:SGD_New_App}
        d X_t = - \nabla f(X_t)\, dt
        + \frac{\eta}{2}\,\nabla^2 f(X_t)\, \nabla f(X_t)\, dt.
    \end{equation}
\end{enumerate}
\end{theorem}

\begin{proof}
For simplicity, we consider gradient descent in one dimension, as generalizing to higher dimensions follows the same steps:
\[
x_{k+1} = x_k - \eta f'(x_k).
\]

We now seek a flow of the form
\[
F(x) = -f'(x) +\alpha f'(x) f''(x),
\]
and just substitute in the expressions in the previous result. Then, we will study the error as a function of $\alpha$. Note that we want to compute
\[
x(t+\eta) = x + \eta F + \frac{\eta^2}{2} F'F + \frac{\eta^3}{6}\big(F'' F^2 + (F')^2 F\big) + O(\eta^4).
\]

We have:
\[
F=-f' + \alpha f' f'',\qquad F'=-f''+\alpha\big((f'')^2+f' f'''\big),\qquad F''=-f'''+\alpha\big(3 f'' f'''+f' f''''\big).
\]

So
\[
\begin{aligned}
x(t+\eta)
&= x
+ \eta\Big(-f' + \alpha f' f''\Big)\\[2mm]
&\quad+ \frac{\eta^2}{2}\Big[
f'f'' - \alpha\big(f'^2 f''' + 2 f'(f'')^2\big)
+ \alpha^2\big(f'^2 f'' f''' + f'(f'')^3\big)
\Big]\\[2mm]
&\quad+ \frac{\eta^3}{6}\Big[
-\big(f'^2 f''' + f'(f'')^2\big)\\
&\qquad\qquad
+ \alpha\big(f'^3 f'''' + 7 f'^2 f'' f''' + 3 f'(f'')^3\big)\\
&\qquad\qquad
- \alpha^2\big(2 f'^3 f'' f'''' + f'^3 (f''')^2 + 11 f'^2 (f'')^2 f''' + 3 f'(f'')^4\big)\\
&\qquad\qquad
+ \alpha^3\big(f'^3 (f'')^2 f'''' + f'^3 f'' (f''')^2 + 5 f'^2 (f'')^3 f''' + f'(f'')^5\big)
\Big]\\[2mm]
&\quad+ O(\eta^4).
\end{aligned}
\]

Assume now that $\alpha =\beta\eta$, we get

\[
\begin{aligned}
x(t+\eta)
&= x - \eta\, f' \\[2mm]
&\quad + \eta^2\Big(\beta+\tfrac12\Big) f' f'' \\[2mm]
&\quad - \frac{\eta^3}{6}\Big[\,(3\beta+1)\, f'^2 f''' + (6\beta+1)\, f'(f'')^2 \Big] \\[2mm]
&\quad + O(\eta^4),
\end{aligned}
\]

For $\alpha=0$ we get gradient flow and hence

\[
x(t+\eta) = x - \eta f' + \tfrac{1}{2}\,\eta^2 f' f'' - \tfrac{1}{6}\,\eta^3 \Big( f'^2 f''' + f'(f'')^2 \Big) + O(\eta^4),
\]
which is the first-order ODE from the literature.

For $\alpha = -\eta/2$

\[
x(t+\eta) = x - \eta f' + \eta^3\left(\tfrac{1}{12}\, f'^2 f''' + \tfrac{1}{3}\, f'(f'')^2 \right) + O(\eta^4),
\]
which is the second-order ODE from the literature.

Finally, for $\alpha = \eta/2$,

\[
x(t+\eta) = x - \eta f' + \eta^2 f' f'' - \tfrac{5}{12}\,\eta^3 f'^2 f''' - \tfrac{2}{3}\,\eta^3 f'(f'')^2 + O(\eta^4),
\]
which is our newly proposed first-order ODE.

\end{proof}

The following theorem formalizes that our new SDE model from Eq.~\ref{l0l1:eq:sgd_sde} is formally a first-order weak approximation for SGD.

\begin{theorem}[SDE approximations of Stochastic Gradient Descent]\label{l0l1:thm:gd_sde}
Consider stochastic gradient descent with constant stepsize $\eta > 0$. Its continuous-time approximations are given by the following SDEs:
\begin{enumerate}
    \item The \textit{first-order} approximation from the literature:
    \begin{equation}\label{l0l1:eq:SGD_FO_App_S}
        d X_t = - \nabla f(X_t)\, dt + \sqrt{\eta \Sigma(X_t)} dW_t.
    \end{equation}
    \item The \textit{second-order} approximation from the literature:
    \begin{equation}\label{l0l1:eq:SGD_SO_App_S}
        d X_t = - \nabla f(X_t)\, dt
        - \frac{\eta}{2}\,\nabla^2 f(X_t)\, \nabla f(X_t)\, dt  + \sqrt{\eta \Sigma(X_t)} dW_t.
    \end{equation}
    \item Our newly proposed \textit{first-order} approximation:
    \begin{equation}\label{l0l1:eq:SGD_New_App_S}
        d X_t = - \nabla f(X_t)\, dt
        + \frac{\eta}{2}\,\nabla^2 f(X_t)\, \nabla f(X_t)\, dt  + \sqrt{\eta \Sigma(X_t)} dW_t.
    \end{equation}
\end{enumerate}
\end{theorem}
Here is the formal proof:
\begin{proof}
We work under the framework and assumptions of Section~\ref{l0l1:sec:Asde}. Let $(x_k)_{k\ge 0}$ denote the SGD iterates with constant stepsize $\eta>0$:
\[
    x_{k+1} = x_k - \eta\, g(x_k,\xi_{k+1}),
\]
where $\{\xi_k\}_{k\ge 1}$ are i.i.d. random variables and $g(\cdot,\xi)$ is an unbiased stochastic gradient estimator:
\[
    \E[g(x,\xi)] = \nabla f(x), \qquad \mathrm{Cov}(g(x,\xi)) = \Sigma(x).
\]
We write the gradient noise as
\[
    \zeta(x,\xi) \coloneqq g(x,\xi) - \nabla f(x),
\]
so that $\E[\zeta(x,\xi)]=0$ and $\E[\zeta(x,\xi)\zeta(x,\xi)^\top]=\Sigma(x)$, with bounded moments up to order $3$, consistent with \citep{li2017stochastic}.

Throughout, we fix $0<\eta<1$ and condition on $x_k=x$.

\paragraph{Step 1: One-step moments of SGD.} Define the one-step increment of SGD by
\[
    \Bar{\Delta} \coloneqq x_{k+1} - x_k = -\eta\,\nabla f(x_k) - \eta\,\zeta(x_k,\xi_{k+1}).
\]
Conditioned on $x_k=x$, we thus have
\[
    \Bar{\Delta} = -\eta\,\nabla f(x) - \eta\,\zeta,
\]
where we write $\zeta := \zeta(x,\xi_{k+1})$.

Writing components as $\Bar{\Delta}_i$, $f_i = \partial_i f$, and $\Sigma_{ij}$ for the $(i,j)$-th entry of $\Sigma(x)$, we get:
\begin{align*}
    \E[\Bar{\Delta}_i \mid x_k=x]
    &= -\eta\,\E\big[ f_i(x) + \zeta_i \mid x_k=x\big]
     = -\eta\,f_i(x),\\[0.5ex]
    \E[\Bar{\Delta}_i \Bar{\Delta}_j \mid x_k=x]
    &= \eta^2\,\E\big[(f_i(x)+\zeta_i)(f_j(x)+\zeta_j)\mid x_k=x\big]\\
    &= \eta^2\big( f_i(x)f_j(x) + \Sigma_{ij}(x)\big).
\end{align*}
Moreover, for any $s\ge 3$ and indices $i_1,\dots,i_s$, we have
\[
    \E\Big[\prod_{\ell=1}^s \Bar{\Delta}_{i_\ell} \,\Big|\, x_k=x\Big] = O(\eta^s) = O(\eta^3),
\]
thanks to the bounded higher moments of $\zeta$.  In particular, there exists $K_4\in \mathcal{G}$ such that
\[
    \E\Big[\prod_{\ell=1}^s\big|\Bar{\Delta}_{i_\ell}\big| \,\Big|\, x_k=x\Big] \le K_4(x)\,\eta^3 \le K_4(x)\,\eta^2,
\]
for all $0<\eta<1$ and all $s\ge 3$.  Hence condition (4) in Theorem~\ref{app:thm:milstein_moment_matching} holds.

\paragraph{Step 2: One-step moments of the SDE family.} We now put the three candidate SDE models in Theorem~\ref{l0l1:thm:gd_sde} into the template of Lemma~\ref{app:lem:small_noise_sde_moments} and Theorem~\ref{app:thm:milstein_moment_matching}.

Fix $\alpha\in\R$ and consider the SDE
\begin{equation}\label{l0l1:eq:sde_alpha_proof}
    dX_t = b_\alpha(X_t)\,dt + \sqrt{\eta}\,\sigma(X_t)\,dW_t,
\end{equation}
with
\[
    b_\alpha(x) \coloneqq -\nabla f(x) + \alpha\,\eta\,\nabla^2 f(x)\,\nabla f(x), \qquad \sigma(x)\sigma(x)^\top = \Sigma(x).
\]
We will later set
\[
    \alpha = 0, -\tfrac12, \tfrac12
\]
to recover the three SDEs in the statement.

Let $X_0 = x$ and define the one-step increment
\[
    \Delta \coloneqq X_\eta - x,
\]
with components $\Delta_i$.  By Lemma~\ref{app:lem:small_noise_sde_moments} applied to~\ref{l0l1:eq:sde_alpha_proof}, we have
\begin{equation}
\begin{split}
    \E[\Delta_i]
    &= b_{\alpha,i}(x)\,\eta
      + \frac12\sum_{j=1}^d b_{\alpha,j}(x)\,\partial_j b_{\alpha,i}(x)\,\eta^2
      + O(\eta^3).
\end{split}
\label{l0l1:eq:delta_first_moment_general}
\end{equation}
\begin{equation}
\begin{split}
    \E[\Delta_i\Delta_j]
    &= \Big[b_{\alpha,i}(x)b_{\alpha,j}(x)
           + \big(\sigma\sigma^\top\big)_{ij}(x)\Big]\eta^2
      + O(\eta^3)\\
    &= \Big[b_{\alpha,i}(x)b_{\alpha,j}(x)
           + \Sigma_{ij}(x)\Big]\eta^2 + O(\eta^3).
\end{split}
\label{l0l1:eq:delta_second_moment_general}
\end{equation}
\begin{equation}
    \E\Big[\prod_{\ell=1}^s\Delta_{i_\ell}\Big]
    = O(\eta^3), \qquad \forall s\ge 3.
\label{l0l1:eq:delta_higher_moments_general}
\end{equation}
All functions above belong to $\mathcal{G}$.

Now plug $b_\alpha(x) = -\nabla f(x) + \alpha\eta\,\nabla^2 f(x)\,\nabla f(x)$ into these expressions.  Write
\[
    h(x) \coloneqq \nabla^2 f(x)\,\nabla f(x), \qquad h_i(x) = \sum_{j=1}^d \partial_{ij} f(x)\,\partial_j f(x).
\]
Then
\[
    b_{\alpha,i}(x) = -f_i(x) + \alpha\,\eta\,h_i(x).
\]

For the \emph{first} moment, using~\ref{l0l1:eq:delta_first_moment_general}, we expand to order $\eta^2$:
\begin{align*}
    \E[\Delta_i]
    &= \Big(-f_i(x) + \alpha\eta\,h_i(x)\Big)\eta
       + \frac12\sum_{j=1}^d
          \Big(-f_j(x) + O(\eta)\Big)\,
          \partial_j\Big(-f_i(x) + O(\eta)\Big)\,\eta^2
       + O(\eta^3)\\
    &= -\eta f_i(x)
       + \alpha\,\eta^2 h_i(x)
       + \frac12\sum_{j=1}^d f_j(x)\,\partial_{j}f_i(x)\,\eta^2
       + O(\eta^3)\\
    &= -\eta f_i(x)
       + \Big(\alpha+\tfrac12\Big) h_i(x)\,\eta^2
       + O(\eta^3).
\end{align*}
In particular,
\begin{equation}\label{l0l1:eq:E_delta_minus_E_bardelta}
    \E[\Delta_i] - \E[\Bar{\Delta}_i]
    = \Big(\alpha+\tfrac12\Big) h_i(x)\,\eta^2 + O(\eta^3)
    = O(\eta^2).
\end{equation}

For the \emph{second} moment, from~\ref{l0l1:eq:delta_second_moment_general} we note that
\[
    b_{\alpha,i}(x)b_{\alpha,j}(x) = \big(-f_i(x) + O(\eta)\big)\big(-f_j(x) + O(\eta)\big) = f_i(x)f_j(x) + O(\eta),
\]
hence
\begin{equation}\label{l0l1:eq:E_delta_delta_minus_E_bardelta_bardelta}
    \E[\Delta_i\Delta_j]
    = \big( f_i(x)f_j(x) + \Sigma_{ij}(x)\big)\,\eta^2 + O(\eta^3),
\end{equation}
so that
\[
    \E[\Delta_i\Delta_j] - \E[\Bar{\Delta}_i\Bar{\Delta}_j] = O(\eta^3) \le K_2(x)\,\eta^2,
\]
for some $K_2\in \mathcal{G}$ and all $0<\eta<1$.  Similarly, combining~\ref{l0l1:eq:delta_higher_moments_general} with the bound on higher moments of $\Bar{\Delta}$ from Step~1, we obtain for $s\ge 3$
\[
    \Big|\E\prod_{\ell=1}^s \Delta_{i_\ell} - \E\prod_{\ell=1}^s \Bar{\Delta}_{i_\ell}\Big| = O(\eta^3) \le K_3(x)\,\eta^2
\]
for some $K_3\in \mathcal{G}$, and we have already seen that
\[
    \E\prod_{\ell=1}^s|\Bar{\Delta}_{i_\ell}| \le K_4(x)\,\eta^2
\]
for appropriate $K_4\in \mathcal{G}$. Thus, all four conditions of Theorem~\ref{app:thm:milstein_moment_matching} are satisfied for~\ref{l0l1:eq:sde_alpha_proof}, for any fixed $\alpha\in\R$.

\paragraph{Step 3: Weak order and identification of the three SDEs.} By Theorem~\ref{app:thm:milstein_moment_matching}, for any fixed $\alpha\in\R$ the SDE
\[
    dX_t = b_\alpha(X_t)\,dt + \sqrt{\eta}\,\sigma(X_t)\,dW_t
\]
is an \emph{order $1$ weak approximation} of the SGD recursion, in the sense of Definition~\ref{app:def:weak_approximation}.

It remains to identify the three specific choices of $\alpha$ that correspond to the SDEs in the statement.

\begin{itemize}
    \item \textbf{Case $\alpha = 0$.} Then $b_0(x) = -\nabla f(x)$, so the SDE~\ref{l0l1:eq:sde_alpha_proof} becomes
    \[
        d X_t = - \nabla f(X_t)\, dt + \sqrt{\eta\,\Sigma(X_t)}\, dW_t,
    \]
    which is exactly the \textit{first}-order SDE approximation from the literature in Eq.~\ref{l0l1:eq:SGD_FO_App_S}.  By Theorem~\ref{app:thm:milstein_moment_matching}, this is an order $1$ weak approximation of SGD.

    \item \textbf{Case $\alpha = -\tfrac12$.} Then
    \[
        b_{-1/2}(x) = -\nabla f(x) - \frac{\eta}{2}\,\nabla^2 f(x)\,\nabla f(x),
    \]
    and~\ref{l0l1:eq:sde_alpha_proof} becomes
    \[
        d X_t = - \nabla f(X_t)\, dt - \frac{\eta}{2}\,\nabla^2 f(X_t)\, \nabla f(X_t)\, dt + \sqrt{\eta\,\Sigma(X_t)}\, dW_t,
    \]
    which is exactly Eq.~\ref{l0l1:eq:SGD_SO_App_S}, the classical \textit{second}-order SDE from the literature. In this case,~\ref{l0l1:eq:E_delta_minus_E_bardelta} shows that
    \[
        \E[\Delta_i] - \E[\Bar{\Delta}_i] = O(\eta^3),
    \]
    so the drift matches to one order higher; combined with the analysis in \citep{li2017stochastic}, this yields a second-order weak approximation.  In particular, it is also an order $1$ weak approximation.

    \item \textbf{Case $\alpha = \tfrac12$.} Then
    \[
        b_{1/2}(x) = -\nabla f(x) + \frac{\eta}{2}\,\nabla^2 f(x)\,\nabla f(x),
    \]
    and~\ref{l0l1:eq:sde_alpha_proof} becomes
    \[
        d X_t = - \nabla f(X_t)\, dt + \frac{\eta}{2}\,\nabla^2 f(X_t)\, \nabla f(X_t)\, dt + \sqrt{\eta\,\Sigma(X_t)}\, dW_t,
    \]
    which is exactly our new SDE model in Eq.~\ref{l0l1:eq:SGD_New_App_S}. As shown above, all four conditions of Theorem~\ref{app:thm:milstein_moment_matching} hold, so this SDE is also an \textit{order $1$ weak approximation} of SGD.
\end{itemize}

This proves that all three SDEs listed in Theorem~\ref{l0l1:thm:gd_sde} are weak approximations of SGD in the sense of Definition~\ref{app:def:weak_approximation}: the first and third are first-order weak approximations, while the second one is the classical second-order stochastic modified equation from the literature.

\end{proof}

\subsection{Comparing ODEs -  An Insight Perspective} \label{l0l1:sec:Compare}

In this section, we showcase how models from the literature fail to properly model the dynamics of GD, especially regarding the constraints on the learning rate to ensure convergence. In contrast, we show that our model is in accordance with GD.

\subsubsection{Quadratic Function}
For didactic reasons, we now compare the proofs for a convergence bound on the loss value $f(x)$ when the loss is a $1$-dimensional convex quadratic function $\tfrac{\lambda x^2}{2}$. \textbf{To avoid overloading the proof with technicalities intrinsic in Itô calculus}, we restrict the analysis to the noiseless and single-node case. The \textit{first}-order ODE is
\begin{equation}
    d X_t = - \nabla f(X_t) dt = -\lambda X_t dt,
\end{equation}
which implies that
\begin{equation}\textstyle
    d f(X_t) = - 2 \lambda f(X_t) dt \implies f(X_t) = f(X_0) e^{-2\lambda t} \overset{t \rightarrow \infty}{\rightarrow} 0,
\end{equation}
somewhat implying that GD converges independently of the constant $L$ and of the learning rate $\eta$. Much differently, the \textit{second}-order ODE \textit{from the literature} is
\begin{equation}\textstyle
    d X_t = - \nabla f(X_t) dt - \frac{\eta}{2}\nabla^2 f(X_t) \nabla f(X_t) dt,
\end{equation}
which implies that
{\small
\begin{align}
    d f(X_t) &  = - \lVert  \nabla f(X_t) \rVert_2^2 dt \textcolor{emphgreen}{\mathbf{-}} \tfrac{\eta}{2} \nabla f(X_t)^{\top}\nabla^2 f(X_t) \nabla f(X_t) dt  = - 2 \lambda f(X_t) dt - \frac{\eta}{2}\lambda X_t^{\top} \lambda \lambda X_t \\
    & = -2 \lambda \left(1 + \frac{\lambda \eta}{2}\right) f(X_t) dt \implies f(X_t) = f(X_0) e^{-2 \lambda \left(1 + \frac{\lambda \eta}{2}\right) t} \overset{t \rightarrow \infty}{\rightarrow} 0,
\end{align}}
which is also inconsistent with the discrete-time analysis since we get convergence for any $\eta>0$.

Now, we try to leverage our new ODE derived in Theorem~\ref{l0l1:thm:gd_ode} and get that:
{\small
\begin{align}
    d f(X_t) &  = - \lVert  \nabla f(X_t) \rVert_2^2 dt \textcolor{orange}{\mathbf{+}}\tfrac{\eta}{2} \nabla f(X_t)^{\top}\nabla^2 f(X_t) \nabla f(X_t) dt  = - 2 \lambda f(X_t) dt + \frac{\eta}{2}\lambda X_t^{\top} \lambda \lambda X_t \\
    & = -2 \lambda \left(1 - \frac{\lambda \eta}{2}\right) f(X_t) dt \implies f(X_t) = f(X_0) e^{-2 \lambda \left(1 - \frac{\lambda \eta}{2}\right) t} \overset{t \rightarrow \infty}{\rightarrow} 0,
\end{align}}
which only converges if $\eta < \frac{2}{\lambda}$. This is consistent with the analysis in discrete time.

\textbf{Conclusion:} First of all, it is immediately apparent that while \textit{first}-order approximations may lead to relevant insights, they prevent us from having a full picture. Second, we demonstrated that the classic \textit{second}-order SDE also led us to results that are inconsistent with the discrete-time analysis. Finally, our model provides a qualitatively faithful description of the true GD dynamics.

\subsubsection{Quartic Function} \label{l0l1:sec:quartic}
Here, we compare the three ODEs listed above as they describe the optimization of a quartic function $f(x) = \frac{x^4}{4}$: We find that the classic ones both fail. First of all, a single step of gradient descent with stepsize $\eta$ reads
\[
    x_{k+1} = x_k - \eta \nabla f(x_k) = x_k - \eta x_k^3 ,
\]
meaning that if $\eta > \tfrac{2}{x_k^2}$ the dynamics \emph{explodes}. In particular,
\begin{equation}
    \frac{f(x_{k+1}) - f(x_k)}{\eta} = - x_k^6 + \frac{3}{2}\eta x_k^8 + O(\eta^2).
\end{equation}
Using the first-order ODE, we obtain
\begin{equation}
    dX_t = - X_t^3 dt \implies f(X_t) = \frac{1}{4(2t + X_0^{-2})^2}
\end{equation}
This model predicts universal convergence with a polynomial rate, but it does \emph{not} capture the exploding behavior observed in GD. Using the second-order ODE, we obtain
\begin{equation}
    dX_t = -X_t^3 dt -\tfrac{3\eta}{2} X_t^5 dt \implies df(X_t) = -X_t^6 dt - \tfrac{3\eta}{2} X_t^8 dt,
\end{equation}
from which we understand that since the additional term is \emph{negative}, this ODE suggests \emph{faster convergence} for larger $\eta$. Using our new ODE, we obtain
\begin{equation}
    dX_t = -X_t^3 dt +\tfrac{3\eta}{2} X_t^5 dt \implies df(X_t) = -X_t^6 dt + \tfrac{3\eta}{2} X_t^8 dt,
\end{equation}
which matches the discrete-time expansion of the loss difference quotient up to $\bigO(\eta^2)$. Importantly, it captures the phenomenon that the learning rate $\eta$ needs to scale inversely to the norm of the iterates for GD to converge.

\paragraph{Conclusion.} On the quartic loss, the first-order ODE predicts convergence for all $\eta$, missing the instability. The second-order ODE from the literature predicts \emph{accelerated convergence} for larger $\eta$, in direct contradiction with GD. In contrast, our new ODE reproduces the key phenomenon: the learning rate $\eta$ needs to scale inversely to the norm of the iterates for GD to converge. Hence, our model provides a qualitatively faithful description of the true GD dynamics.

\subsection{Diffusion Approximation for the Loss in SGD}
In this section, we propose an alternative approach to the derivation of a continuous-time model for SGD. Rather than modeling the iterates and use the Itô's Lemma to study the SDE of the loss function, we try a new approach: We directly investigate the possibility of directly modeling the dynamics of the loss. Consider stochastic gradient descent (SGD) with constant stepsize $\eta > 0$:
\begin{equation}
    x_{t+1} = x_t - \eta g_t,
    \qquad g_t = \nabla f(x_t) + \zeta_t,
\end{equation}
where $f:\mathbb{R}^d \to \mathbb{R}$ is smooth, $\zeta_t$ is the gradient noise satisfying
\[
\mathbb{E}[\zeta_t \mid x_t] = 0, \qquad \mathrm{Cov}(\zeta_t \mid x_t) = \Sigma(x_t).
\]
We study the dynamics of the \emph{loss process} $Y_t := f(x_t)$.

\paragraph{Step 1. Taylor expansion of the loss.} Using a second-order Taylor expansion around $x_t$, for $h = -\eta g_t$ we have
\begin{align}
    f(x_{t+1})
    &= f(x_t + h) \nonumber \\
    &= f(x_t) + \nabla f(x_t)^\top h
       + \tfrac{1}{2} h^\top \nabla^2 f(x_t) h
       + O(\|h\|^3).
\end{align}
Substituting $h = -\eta g_t$ gives
\begin{equation}
    f(x_{t+1}) - f(x_t)
    = -\eta \nabla f(x_t)^\top g_t
    + \tfrac{\eta^2}{2} g_t^\top \nabla^2 f(x_t)\, g_t
    + O(\eta^3).
    \label{l0l1:eq:loss_increment}
\end{equation}

\paragraph{Step 2. Expansion of stochastic terms.} Expanding with $g_t = \nabla f(x_t) + \zeta_t$ yields
\begin{align}
    f(x_{t+1}) - f(x_t)
    &= -\eta \|\nabla f(x_t)\|^2
       - \eta \nabla f(x_t)^\top \zeta_t \nonumber \\
    &\quad + \tfrac{\eta^2}{2}\nabla f(x_t)^\top \nabla^2 f(x_t)\nabla f(x_t) \\
    & \quad + \tfrac{\eta^2}{2}\zeta_t^\top \nabla^2 f(x_t)\zeta_t
       + \eta^2 \nabla f(x_t)^\top \nabla^2 f(x_t)\zeta_t
       + O(\eta^3).
    \label{l0l1:eq:loss_increment_expanded}
\end{align}

\paragraph{Step 3. Drift and volatility.} Taking the conditional expectation given $x_t$,
\begin{align}
    \mathbb{E}[f(x_{t+1}) - f(x_t) \mid x_t]
    &= -\eta \|\nabla f(x_t)\|^2 \nonumber \\
    &\quad + \tfrac{\eta^2}{2}\nabla f(x_t)^\top \nabla^2 f(x_t)\nabla f(x_t)
       + \tfrac{\eta^2}{2}\operatorname{tr}\big(\nabla^2 f(x_t)\Sigma(x_t)\big)
       + O(\eta^3).
\end{align}
The stochastic fluctuations arise from the linear terms in $\zeta_t$,
\[
-\eta \nabla f(x_t)^\top \zeta_t + \eta^2 \nabla f(x_t)^\top \nabla^2 f(x_t)\zeta_t,
\]
whose leading-order contribution is
\[
-\eta \nabla f(x_t)^\top \zeta_t.
\]
This term has conditional variance
\[
\mathrm{Var}\left(-\eta \nabla f(x_t)^\top \zeta_t \,\big|\, x_t\right) = \eta^2 \nabla f(x_t)^\top \Sigma(x_t)\, \nabla f(x_t).
\]

\paragraph{Step 4. Continuous-time limit.} Rescaling time by $s = t\eta$ and letting $\eta \to 0$, the increments~\ref{l0l1:eq:loss_increment_expanded} converge in distribution to the diffusion
\begin{equation}
    dY_s
    = \Big(-\|\nabla f(X_s)\|^2
       + \tfrac{\eta}{2}\nabla f(X_s)^\top \nabla^2 f(X_s)\nabla f(X_s)
       + \tfrac{\eta}{2}\operatorname{tr}\big(\nabla^2 f(X_s)\Sigma(X_s)\big)\Big)\,ds
       + G(X_s)\, dW_s,
\end{equation}
where $W_s$ is a standard Brownian motion and the scalar volatility $G(x)$ is defined by
\begin{equation}
    G(x)^2 = \nabla f(x)^\top \Sigma(x)\, \nabla f(x).
\end{equation}
Interestingly, this SDE is the same one that one gets by applying Itô's Lemma on $f(X_t)$ under the dynamics of our newly proposed SDE in Eq.~\ref{l0l1:eq:sgd_sde}, which consolidates the intuition that our model properly captures the dynamics of SGD faithfully.

\section{Theoretical Results}

\paragraph{Assumptions and notation.} In line with \citep{compagnoni2025unbiased}, we assume that the stochastic gradient of the $i$-th client is given by $\nabla f_{\gamma_i}(x) = \nabla f(x) + Z_i(x)$, where $Z_i(x)$ denotes the gradient noise and $Z_i(x)$ is independent of $Z_j(x)$ for $i \neq j$. If $Z_i(x) \in L^1(\R^d)$, we assume $\E[Z_i(x)] = 0$, and if $Z_i(x) \in L^2(\R^d)$, we assume $Cov(Z_i(x)) = \Sigma_i(x)$ (we omit the size of the batch $\gamma$ unless relevant) s.t. $\sqrt{\Sigma_i(x)}$ is bounded, Lipschitz, satisfies affine growth, and together with its derivatives, it grows at most polynomially fast \citet[Definition~2.5]{Malladi2022AdamSDE}. Importantly, we assume that all $Z_i(x)$ have a smooth and bounded probability density function whose derivatives are all integrable: A common assumption in the literature is for $Z_i(x)$ to be Gaussian \citep{ahn2012bayesian,chen2014stochastic,mandt2016variational,mandt2017stochastic,zhu2019anisotropic,wu2020noisy,Xie2021}: See \citet{jastrzkebski2017three} for the justification why this could be the case. Differently, our assumption allows for heavy-tailed distributions such as the Student's t. It is important to point out that \citet{li2017stochastic,mertikopoulos2018convergence,raginsky2012continuous,zhu2019anisotropic,mandt2016variational,ahn2012bayesian,jastrzkebski2017three} use a Gaussian noise with a constant covariance matrix to model batch noise.

\subsection{Distributed SGD}

\subsubsection{First Order SDE}

The following is the \textit{first}-order SDE model of DSGD \citet[Theorem~3.2]{compagnoni2025unbiased}. Let us consider the stochastic process $ X_t \in \mathbb{R}^{d} $ defined as the solution of

\begin{equation}\label{l0l1:eq:DUSGD_SDE_App_First}
    d X_t = - \nabla f(X_t) dt + \sqrt{\frac{\eta}{N}} \sqrt{\hat{\Sigma}(X_t)} dW_t,
\end{equation}
where $\hat{\Sigma}(x)\eqdef  \frac{1}{N} \sum_{i=1}^{N} \Sigma_i(x)$ is the average of the covariance matrices of the $N$ clients.

\begin{theorem}
\label{l0l1:thm:DSGD_App}
    Let $f$ be $(L_0,L_1)$-smooth, $ \lVert\Sigma_i(x)\rVert_{\infty} < \sigma_{0,i}^2 + \sigma_{1,i}^2 \lVert \nabla f(x) \rVert_2^2$, the learning rate scheduler $\eta_t$ s.t. $\phi_t^{(i)} = \int_0^t (\eta_s)^i ds$, $\phi_t^{(1)} \overset{t \rightarrow \infty}{\rightarrow} \infty$, $\frac{\phi_t^{(2)}}{\phi_t^{(1)}} \overset{t \rightarrow \infty}{\rightarrow} 0$, $\overline{\sigma_0^2}\eqdef \frac{1}{N} \sum_{i=1}^{N} \sigma_{0,i}^2$, and $\overline{\sigma_1^2}\eqdef \frac{1}{N} \sum_{i=1}^{N} \sigma_{1,i}^2$. Then, for $0 < \epsilon <1$,
\begin{equation}\label{l0l1:eq:StepDSGD_App_First}
    \eta \eta_t < \frac{2 N \epsilon}{d\left(  \overline{\sigma_1^2} L_0 + \overline{\sigma_0^2}L_1 + L_1 \overline{\sigma_1^2}  \E\left[\lVert \nabla f(X_t) \rVert_2 \right]\right) },
\end{equation}
and for a random time $\Hat{t}$ with distribution $\frac{\eta_t}{\phi_t^{(1)}}$, we have that
\begin{equation}
   \E \left[\lVert \nabla f(X_{\Hat{t}}) \rVert_2^2 \right] \leq \frac{1}{ \phi_t^{(1)}(1-\epsilon)} \left( f(X_0) - f(X_*)  + \phi_t^{(2)} \frac{\eta d (L_0 + L_1) (\overline{\sigma_0^2} + \overline{\sigma_1^2} )}{2 N}  \right) \overset{t \rightarrow \infty}{\rightarrow} 0.
\end{equation}
\end{theorem}

\begin{proof}
Using Itô's Lemma and using a learning rate scheduler $\eta_t$ during the derivation of the SDE, we have
\begin{align}
    d (f(X_t) - f(X_*))  = & - \eta_t \lVert \nabla f(X_t) \rVert_2^2 dt + \mathcal{O}(\text{Noise}) + (\eta_t)^2\frac{\eta}{2 N} \tr(\nabla^2 f(X_t) \tilde{\Sigma}(X_t)) dt \\
     \leq & - \eta_t \lVert \nabla f(X_t) \rVert_2^2 dt + \mathcal{O}(\text{Noise}) \\
      &+ (\eta_t)^2\frac{\eta  (\overline{\sigma_0^2} + \overline{\sigma_1^2}\lVert \nabla f(X_t) \rVert_2^2 )d(L_0+L_1\lVert \nabla f(X_t) \rVert)}{2 N} dt,
\end{align}
where we used that $\tr \left( \nabla^2 f(x) \tilde{\Sigma}(x) \right) \leq  d \lVert \nabla^2 f(x) \rVert_{\infty} \lVert \tilde{\Sigma}(x) \rVert_{\infty}$ together with the smoothness and noise assumptions. Importantly, $\mathcal{O}(\text{Noise}) = \sqrt{\tilde{\Sigma}(X_t)} \nabla f(X_t) d W_t$.

\textbf{Phase $1$:} If $\lVert \nabla f(X_t) \rVert \leq 1 $, we have that
\begin{equation}
    d (f(X_t) - f(X_*)) \leq - \eta_t \lVert \nabla f(X_t) \rVert_2^2 dt + (\eta_t)^2\frac{\eta  (\overline{\sigma_0^2} + \overline{\sigma_1^2} )d(L_0+L_1)}{2 N} dt  + \mathcal{O}(\text{Noise}),
\end{equation}

\textbf{Phase $2$:} If $\lVert \nabla f(X_t) \rVert > 1 $, we have
\begin{align}
    d (f(X_t) - f(X_*)) & = - \eta_t \lVert \nabla f(X_t) \rVert_2^2 dt + \mathcal{O}(\text{Noise}) + (\eta_t)^2\frac{\eta}{2 N} \tr(\nabla^2 f(X_t) \tilde{\Sigma}(X_t)) dt \\
    & \leq - \eta_t \lVert \nabla f(X_t) \rVert_2^2 dt + \mathcal{O}(\text{Noise}) \\
    & + (\eta_t)^2\frac{\eta  (\overline{\sigma_0^2} + \overline{\sigma_1^2}\lVert \nabla f(X_t) \rVert_2^2 )d(L_0+L_1\lVert \nabla f(X_t) \rVert)}{2 N} dt \\
    & = -\eta_t \lVert \nabla f(X_t) \rVert_2^2\left(1 - \frac{\eta_t \eta    d }{2 N} \left( \overline{\sigma_1^2} L_0 + \overline{\sigma_0^2}L_1 + L_1 \overline{\sigma_1^2}\lVert \nabla f(X_t) \rVert_2 \right)\right) dt \\
    & + (\eta_t)^2\frac{\eta  \overline{\sigma_0^2}dL_0}{2 N} dt + \mathcal{O}(\text{Noise}).
\end{align}
By taking a worst-case scenario approach, we merge these two bounds into a single one:
\begin{align}
    d (f(X_t) - f(X_*)) & \leq -\eta_t \lVert \nabla f(X_t) \rVert_2^2\left(1 - \frac{\eta_t \eta d }{2 N} \left( \overline{\sigma_1^2} L_0 + \overline{\sigma_0^2}L_1 + L_1 \overline{\sigma_1^2}\lVert \nabla f(X_t) \rVert_2 \right)\right) dt\\
    & + (\eta_t)^2\frac{\eta d (L_0 + L_1) (\overline{\sigma_0^2} + \overline{\sigma_1^2} )}{2 N} dt + \mathcal{O}(\text{Noise}).
\end{align}
Therefore, for $0<\epsilon <1$ we have that if
\begin{equation}
    1 - \frac{\eta_t \eta d }{2 N} \left( \overline{\sigma_1^2} L_0 + \overline{\sigma_0^2}L_1 + L_1 \overline{\sigma_1^2}\lVert \nabla f(X_t) \rVert_2 \right) > 1 - \epsilon,
\end{equation}
or, equivalently
\begin{equation}
    \eta \eta_t < \frac{2 N \epsilon}{d\left(  \overline{\sigma_1^2} L_0 + \overline{\sigma_0^2}L_1 + L_1 \overline{\sigma_1^2}\lVert \nabla f(X_t) \rVert_2\right) },
\end{equation}
we have that
\begin{align}
    d (f(X_t) - f(X_*)) & \leq -\eta_t \lVert \nabla f(X_t) \rVert_2^2\left(1 - \epsilon\right) dt  + (\eta_t)^2\frac{\eta d (L_0 + L_1) (\overline{\sigma_0^2} + \overline{\sigma_1^2} )}{2 N} dt + \mathcal{O}(\text{Noise}).
\end{align}
Therefore,
\begin{equation}
    \eta_t \lVert \nabla f(X_t) \rVert_2^2\left(1 - \epsilon\right) dt \leq - d (f(X_t) - f(X_*)) + (\eta_t)^2\frac{\eta d (L_0 + L_1) (\overline{\sigma_0^2} + \overline{\sigma_1^2} )}{2 N} dt + \mathcal{O}(\text{Noise}).
\end{equation}
Dividing by $1-\epsilon$, integrating over time, and using the martingality of the noise term under the expected value,
\begin{equation}
    \int_0^t \eta_s \E\lVert \nabla f(X_s) \rVert_2^2 ds \leq \frac{1}{1-\epsilon} \left( f(X_0) - f(X_*) +  \phi_t^{(2)} \frac{\eta d (L_0 + L_1) (\overline{\sigma_0^2} + \overline{\sigma_1^2} )}{2 N} \right).
\end{equation}
Dividing by $\phi_t^{(1)}$ and by the Law of the Unconscious Statistician, we have that
\begin{equation}
   \E \left[\lVert \nabla f(X_{\Hat{t}}) \rVert_2^2 \right] \leq \frac{1}{ \phi_t^{(1)}(1-\epsilon)} \left( f(X_0) - f(X_*)  + \phi_t^{(2)} \frac{\eta d (L_0 + L_1) (\overline{\sigma_0^2} + \overline{\sigma_1^2} )}{2 N}  \right) \overset{t \rightarrow \infty}{\rightarrow} 0,
\end{equation}
where $\Hat{t}$, is a random time with distribution $\frac{\eta_{\Hat{t}}}{\phi_t^{(1)}}$.

Finally, for practical reasons, we leverage the distributed setting to tighten the requirements on the learning rate scheduler to make it experimentally viable (see Section~\ref{l0l1:subsec:constructive_adaptivity} for the details), and require
\begin{equation}
    \eta \eta_t < \frac{2 N \epsilon}{d\left(  \overline{\sigma_1^2} L_0 + \overline{\sigma_0^2}L_1 + L_1 \overline{\sigma_1^2}  \E\left[\lVert \nabla f(X_t) \rVert_2 \right] \right) }.
\end{equation}
\end{proof}

\subsubsection{Our New First-Order SDE for DSGD }

The following is the \textit{first}-order SDE model of DSGD and is a straightforward generalization of \citet[Theorem~3.2]{compagnoni2025unbiased} and Remark~\ref{l0l1:rem:NewModels}. Let us consider the stochastic process $ X_t \in \mathbb{R}^{d} $ defined as the solution of

\begin{equation}\label{l0l1:eq:DUSGD_SDE_App_Second}
    d X_t = - \nabla f(X_t) dt + \frac{\eta}{2} \nabla^2 f(X_t) \nabla f(X_t) dt + \sqrt{\frac{\eta}{N}} \sqrt{\hat{\Sigma}(X_t)} dW_t,
\end{equation}
where $\hat{\Sigma}(x)\eqdef  \frac{1}{N} \sum_{i=1}^{N} \Sigma_i(x)$ is the average of the covariance matrices of the $N$ clients.

\begin{theorem}
\label{l0l1:thm:DSGD_App_2nd}
    Let $f$ be $(L_0,L_1)$-smooth, $ \lVert\Sigma_i(x)\rVert_{\infty} < \sigma_{0,i}^2 + \sigma_{1,i}^2 \lVert \nabla f(x) \rVert_2^2$, the learning rate scheduler $\eta_t$ s.t. $\phi_t^{(i)} = \int_0^t (\eta_s)^i ds$, $\phi_t^{(1)} \overset{t \rightarrow \infty}{\rightarrow} \infty$, $\frac{\phi_t^{(2)}}{\phi_t^{(1)}} \overset{t \rightarrow \infty}{\rightarrow} 0$, $\overline{\sigma_0^2}\eqdef \frac{1}{N} \sum_{i=1}^{N} \sigma_{0,i}^2$, and $\overline{\sigma_1^2}\eqdef \frac{1}{N} \sum_{i=1}^{N} \sigma_{1,i}^2$. Then, for $0 < \epsilon <1$,
\begin{equation}\label{l0l1:eq:StepDSGD_App_Second}
    \eta \eta_t < \frac{2 \epsilon}{L_0+L_1 \E\left[\lVert \nabla f(X_t) \rVert \right]+  \frac{d}{N}\left( \overline{\sigma_1^2} L_0 + \overline{\sigma_0^2}L_1 + L_1 \overline{\sigma_1^2}\E\left[\lVert \nabla f(X_t) \rVert \right] \right)},
\end{equation}
and for a random time $\Hat{t}$ with distribution $\frac{\eta_t}{\phi_t^{(1)}}$, we have that
\begin{equation}
   \E \left[\lVert \nabla f(X_{\Hat{t}}) \rVert_2^2 \right] \leq \frac{1}{ \phi_t^{(1)}(1-\epsilon)} \left( f(X_0) - f(X_*)  + \frac{\eta \phi_t^{(2)}}{2 N} (L_0+L_1) d \overline{\sigma_0^2} \right) \overset{t \rightarrow \infty}{\rightarrow} 0.
\end{equation}
\end{theorem}

\begin{proof}
Using Itô's Lemma and using a learning rate scheduler $\eta_t$ during the derivation of the SDE, we have that for $\mathcal{O}(\text{Noise}) = \sqrt{\tilde{\Sigma}(X_t)} \nabla f(X_t) d W_t$,
\begin{align}
    d (f(X_t) - f(X_*)) & = - \eta_t \lVert \nabla f(X_t) \rVert_2^2 dt + \frac{\eta \eta_t^2}{2} \left( \nabla f(X_t) \right)^{\top} \nabla^2 f(X_t) \nabla f(X_t) dt \\
    & + \mathcal{O}(\text{Noise}) + (\eta_t)^2\frac{\eta}{2 N} \tr(\nabla^2 f(X_t) \tilde{\Sigma}(X_t)) dt \\
    & \leq - \eta_t \lVert \nabla f(X_t) \rVert_2^2 dt + \frac{\eta \eta_t^2}{2} (L_0+L_1\lVert \nabla f(X_t) \rVert) \lVert \nabla f(X_t) \rVert^2 dt \\
    & +  \mathcal{O}(\text{Noise})  + (\eta_t)^2\frac{\eta  (\overline{\sigma_0^2} + \overline{\sigma_1^2}\lVert \nabla f(X_t) \rVert_2^2 )d(L_0+L_1\lVert \nabla f(X_t) \rVert)}{2 N} dt.
\end{align}

\textbf{Phase $1$:} If $\lVert \nabla f(X_t) \rVert \leq 1 $,

\begin{align}
      d (f(X_t) - f(X_*)) & \leq -\lVert \nabla f(X_t) \rVert_2^2 \left( \eta_t - \frac{\eta \eta_t^2}{2}(L_0 +  L_1 \lVert \nabla f(X_t) \rVert_2) \left( 1 + \frac{d \overline{\sigma_1^2}}{N}\right) \right)dt \\
      & + \frac{\eta \eta_t^2}{2 N} .(L_0+L_1) d \overline{\sigma_0^2} dt +  \mathcal{O}(\text{Noise}).
\end{align}

\textbf{Phase $2$:} If $\lVert \nabla f(X_t) \rVert > 1 $, we have
\begin{align}
    d (f(X_t) - f(X_*)) &  \leq - \eta_t \lVert \nabla f(X_t) \rVert_2^2 dt +  \frac{\eta \eta_t^2}{2} (L_0+L_1\lVert \nabla f(X_t) \rVert) \lVert \nabla f(X_t) \rVert^2 dt \\
    & + \mathcal{O}(\text{Noise}) + (\eta_t)^2\frac{\eta  (\overline{\sigma_0^2} + \overline{\sigma_1^2}\lVert \nabla f(X_t) \rVert_2^2 )d(L_0+L_1\lVert \nabla f(X_t) \rVert)}{2 N} dt \\
    & = -\eta_t \lVert \nabla f(X_t) \rVert_2^2\left[1 - \frac{\eta_t \eta    }{2 } \left[ (L_0+L_1\lVert \nabla f(X_t) \rVert ) \left[1 + \frac{d \overline{\sigma_1^2}}{N}\right]+  \frac{d \overline{\sigma_0^2}L_1}{N}   \right] \right] dt \nonumber \\ 
    & + (\eta_t)^2\frac{\eta  \overline{\sigma_0^2}dL_0}{2 N} dt +  \mathcal{O}(\text{Noise}).
\end{align}

By taking a worst-case scenario approach, we merge these two bounds into a single one:

\begin{align}
    d (f(X_t) - f(X_*)) & \leq -\eta_t \lVert \nabla f(X_t) \rVert_2^2\left[1 - \frac{\eta_t \eta    }{2 } \left[( L_0+L_1\lVert \nabla f(X_t) \rVert ) \left[1 + \frac{d \overline{\sigma_1^2}}{N}\right]+  \frac{d \overline{\sigma_0^2}L_1}{N}   \right] \right] dt \nonumber \\
    & + (\eta_t)^2  \frac{\eta}{2 N} (L_0+L_1) d \overline{\sigma_0^2} dt +  \mathcal{O}(\text{Noise}).
\end{align}
With arguments that follow the same steps we detailed in the proof of Theorem~\ref{l0l1:thm:DSGD_App}, for $0<\epsilon <1$, we have that if
\begin{equation}
    \eta \eta_t < \frac{2 \epsilon}{L_0+L_1\lVert \nabla f(X_t) \rVert+  \frac{d}{N}\left( \overline{\sigma_1^2} L_0 + \overline{\sigma_0^2}L_1 + L_1 \overline{\sigma_1^2}\lVert \nabla f(X_t) \rVert_2 \right)},
\end{equation}
by integrating over time and by the Law of the Unconscious Statistician, we have that
\begin{equation}
   \E \left[\lVert \nabla f(X_{\Hat{t}}) \rVert_2^2 \right] \leq \frac{1}{ \phi_t^{(1)}(1-\epsilon)} \left( f(X_0) - f(X_*)  + \frac{\eta \phi_t^{(2)}}{2 N} (L_0+L_1) d \overline{\sigma_0^2} \right) \overset{t \rightarrow \infty}{\rightarrow} 0,
\end{equation}
where $\Hat{t}$, is a random time with distribution $\frac{\eta_{\Hat{t}}}{\phi_t^{(1)}}$.

Finally, for practical reasons, we leverage the distributed setting to tighten the requirements on the learning rate scheduler to make it experimentally viable, and rather require
\begin{equation}
    \eta \eta_t < \frac{2 \epsilon}{L_0+L_1 \E\left[\lVert \nabla f(X_t) \rVert \right]+  \frac{d}{N}\left( \overline{\sigma_1^2} L_0 + \overline{\sigma_0^2}L_1 + L_1 \overline{\sigma_1^2}\E\left[\lVert \nabla f(X_t) \rVert \right] \right)}.
\end{equation}
\end{proof}
\begin{remark}
This condition compares a (deterministic) stepsize schedule to a bound that involves $\E\!\left[\lVert \nabla f(X_t) \rVert\right]$, which in turn depends on the (random) training trajectory. As such, it should be understood as a \emph{sufficient} stability criterion that generally cannot be certified \emph{a priori}. Our goal is not to propose an immediately implementable rule, but rather to provide quantitative guidance: the bound makes explicit how the key factors in the dynamics (e.g., curvature, noise, compression) jointly shape the stability region.
\end{remark}

\subsection{Distributed Compressed SGD with Unbiased Compression}

\subsubsection{First Order SDE}

The following is the \textit{first}-order SDE model of DCSGD \citet[Theorem~3.6]{compagnoni2025unbiased}. Let us consider the stochastic process $ X_t \in \mathbb{R}^{d} $ defined as the solution of

\begin{equation}\label{l0l1:eq:DCSGD_SDE_App_First}
    d X_t = - \nabla f(X_t) dt + \sqrt{\frac{\eta}{N}} \sqrt{\Tilde{\Sigma}(X_t)} dW_t,
\end{equation}
where for $\Phi_{\xi_i,\gamma_i}(x) := \mathcal{C}_{\xi_i} \left( \nabla f_{\gamma_i} (x) \right) - \nabla f_{\gamma_i}(x)$ \small
\begin{equation}
    \Tilde{\Sigma}(x) = \frac{1}{ N} \sum_{i=1}^{ N} \left( \E_{\xi_i \gamma_i} \left[ \Phi_{\xi_i,\gamma_i}(x)\Phi_{\xi_i,\gamma_i}(x)^{\top} \right] + \Sigma_i(x) \right).
\end{equation}

\begin{theorem}
    Let $f$ be $(L_0,L_1)$-smooth, the learning rate scheduler $\eta_t$ such that $\phi_t^{(i)} = \int_0^t (\eta_s)^i ds$, $\phi_t^{(1)} \overset{t \rightarrow \infty}{\rightarrow} \infty$, $\frac{\phi_t^{(2)}}{\phi_t^{(1)}} \overset{t \rightarrow \infty}{\rightarrow} 0$, and $\overline{\sigma^2 \omega}\eqdef \frac{1}{N} \sum_{i=1}^{N} \sigma_i^2 \omega_i$. Then, for $0 < \epsilon <1$,
\begin{equation}\label{l0l1:eq:StepDCSGD_App_First}
    \eta \eta_t < \frac{2 N \epsilon}{ \overline{\omega} L_0 + \left(\overline{\sigma^2}d  +   d \overline{ \sigma^2 \omega } \right)L_1 +  \overline{\omega} L_1  \E\left[\lVert \nabla f(X_t) \rVert_2 \right] },
\end{equation}
and for a random time $\Hat{t}$ with distribution $\frac{\eta_t}{\phi_t^{(1)}}$, we have that
\begin{equation}
   \E \left[\lVert \nabla f(X_{\Hat{t}}) \rVert_2^2 \right] \leq \frac{1}{ \phi_t^{(1)} (1-\epsilon)} \left( f(X_0) - f(X_*)  + \phi_t^{(2)}\frac{\eta (L_0 + L_1) d \left( \overline{\sigma^2}  +  \overline{ \sigma^2 \omega } \right) }{2 N}  \right) \overset{t \rightarrow \infty}{\rightarrow} 0.
\end{equation}
\end{theorem}
\begin{proof}
Since it holds that $$\E_{\xi_i,\gamma_i} \lVert \left(  \mathcal{C}_{\xi_i} \left( \nabla f_{\gamma_i} (x) \right) - \nabla f(x) \right) \rVert_2^2 \leq  \omega_i \lVert \nabla f(x) \rVert_2^2 + d \sigma_i^2(\omega_i+1),$$ we have that for $\mathcal{O}(\text{Noise}) = \sqrt{\tilde{\Sigma}(X_t)} \nabla f(X_t) d W_t$,
\begin{align}
    d (f(X_t) - f(X_*)) & = - \eta_t \lVert \nabla f(X_t) \rVert_2^2 dt + \mathcal{O}(\text{Noise})\\
    &+ (\eta_t)^2\frac{\eta (L_0+L_1\lVert \nabla f(X_t) \rVert_2)}{2 N} \left(\frac{1}{N} \sum_{i=1}^N  \E_{\xi_i,\gamma_i} \lVert \left(  \mathcal{C}_{\xi_i} \left( \nabla f_{\gamma_i} (x) \right) - \nabla f(x) \right) \rVert_2^2\right) dt \\
    & \leq - \eta_t \lVert \nabla f(X_t) \rVert_2^2 dt + \mathcal{O}(\text{Noise})\\
    &+ (\eta_t)^2\frac{\eta (L_0+L_1\lVert \nabla f(X_t) \rVert_2)}{2 N} \left(\overline{\omega}\lVert \nabla f(X_t) \rVert_2^2 + \overline{\sigma^2}d  +  d \overline{\sigma^2 \omega} \right) dt.
\end{align}

\textbf{Phase 1:} If $\lVert \nabla f(X_t) \rVert_2 \leq 1$, then we have that
\begin{align}
     d (f(X_t) - f(X_*)) & \leq -  \lVert \nabla f(X_t) \rVert_2^2 \left( \eta_t - \frac{\eta (L_0 + L_1) \overline{\omega}}{2 N} (\eta_t)^2 \right)dt \\
    & + (\eta_t)^2 \frac{\eta (L_0 + L_1) d }{2 N} \left( \overline{\sigma^2}  +  \overline{ \sigma^2 \omega } \right)dt + \mathcal{O}(\text{Noise}).
\end{align}

\textbf{Phase 2:} If $\lVert \nabla f(X_t) \rVert_2 >1$, we have that
\begin{align}
    d (f(X_t) - f(X_*)) &  \leq - \eta_t \lVert \nabla f(X_t) \rVert_2^2 dt + \mathcal{O}(\text{Noise})\\
    &+ (\eta_t)^2\frac{\eta (L_0+L_1\lVert \nabla f(X_t) \rVert_2)}{2 N} \left(\overline{\omega}\lVert \nabla f(X_t) \rVert_2^2 + \overline{\sigma^2}d  +   d \overline{ \sigma^2 \omega }  \right) dt \\
    & \leq -\eta_t \lVert \nabla f(X_t) \rVert_2^2 \left( 1 - \frac{\eta_t \eta}{2 N} \left( \overline{\omega} L_0 + d \left(\overline{\sigma^2} + \overline{ \sigma^2 \omega } \right)L_1 +  \overline{\omega} L_1  \lVert \nabla f(X_t) \rVert_2 \right) \right) dt \\
    & + \eta_t^2 \frac{\eta L_0 d}{2 N} \left( \overline{\sigma^2}  +   \overline{ \sigma^2 \omega }  \right) dt +  \mathcal{O}(\text{Noise}).
\end{align}

By taking a worst-case scenario approach, we merge these two bounds into a single one. With arguments that follow the same steps we detailed in the proof of Theorem~\ref{l0l1:thm:DSGD_App}, we have that for $0<\epsilon <1$, we have that if
\begin{equation}
    \eta \eta_t < \frac{2 N \epsilon}{ \overline{\omega} L_0 + d\left(\overline{\sigma^2} + \overline{ \sigma^2 \omega } \right)L_1 +  \overline{\omega} L_1  \lVert \nabla f(X_t) \rVert_2 },
\end{equation}
by integrating over time and by the Law of the Unconscious Statistician, we have that
\begin{equation}
   \E \left[\lVert \nabla f(X_{\Hat{t}}) \rVert_2^2 \right] \leq \frac{1}{ \phi_t^{(1)} (1-\epsilon)} \left( f(X_0) - f(X_*)  + \phi_t^{(2)}\frac{\eta (L_0 + L_1) d \left( \overline{\sigma^2}  +  \overline{ \sigma^2 \omega } \right) }{2 N}  \right) \overset{t \rightarrow \infty}{\rightarrow} 0,
\end{equation}
where $\Hat{t}$, is a random time with distribution $\frac{\eta_{\Hat{t}}}{\phi_t^{(1)}}$.

Finally, for practical reasons, we leverage the distributed setting to tighten the requirements on the learning rate scheduler to make it experimentally viable, and rather require
\begin{equation}
    \eta \eta_t < \frac{2 N \epsilon}{ \overline{\omega} L_0 + \left(\overline{\sigma^2}d  +   d \overline{ \sigma^2 \omega } \right)L_1 +  \overline{\omega} L_1  \E\left[\lVert \nabla f(X_t) \rVert_2 \right] }.
\end{equation}
\end{proof}

Finally, one can generalize this result to cover the $(\sigma_0^2,\sigma_1^2)$-Variance.

\begin{theorem}
    Let $f$ be $(L_0,L_1)$-smooth, $ \max(\Sigma_i(x)) < \sigma_{0,i}^2 + \sigma_{1,i}^2 \lVert \nabla f(x) \rVert_2^2$, the  learning rate scheduler $\eta_t$ such that $\phi_t^{(i)} = \int_0^t (\eta_s)^i ds$, $\phi_t^{(1)} \overset{t \rightarrow \infty}{\rightarrow} \infty$, $\frac{\phi_t^{(2)}}{\phi_t^{(1)}} \overset{t \rightarrow \infty}{\rightarrow} 0$,  $\overline{\sigma_0^2}\eqdef \frac{1}{N} \sum_{i=1}^{N} \sigma_{0,i}^2$, $\overline{\sigma_1^2}\eqdef \frac{1}{N} \sum_{i=1}^{N} \sigma_{1,i}^2$,  $\overline{\sigma_0^2 \omega}\eqdef \frac{1}{N} \sum_{i=1}^{N} \sigma_{0,i}^2 \omega_i$, and $\overline{\sigma_1^2 \omega}\eqdef \frac{1}{N} \sum_{i=1}^{N} \sigma_{1,i}^2 \omega_i$. Then, for $0 < \epsilon <1$,
\begin{equation}
    \eta \eta_t < \frac{2 N \epsilon}{  L_0(\overline{\omega} + d (\overline{\sigma_1^2 \omega} + \overline{\sigma_1^2})) +  L_1 d\left(\overline{\sigma_0^2}  +  \overline{ \sigma_0^2 \omega } \right) +  L_1(\overline{\omega} + d(\overline{\sigma_1^2 \omega} + \overline{\sigma_1^2}))   \E\left[\lVert \nabla f(X_t) \rVert_2 \right] },
\end{equation}
and for a random time $\Hat{t}$ with distribution $\frac{\eta_t}{\phi_t^{(1)}}$, we have that
\begin{equation}
   \E \left[\lVert \nabla f(X_{\Hat{t}}) \rVert_2^2 \right] \leq \frac{1}{(1-\epsilon) \phi_t^{(1)}} \left( f(X_0) - f(X_*)  + \phi_t^{(2)} \frac{  L_0(\overline{\omega} + d (\overline{\sigma_1^2 \omega} + \overline{\sigma_1^2})) +  L_1 d\left(\overline{\sigma_0^2}  +  \overline{ \sigma_0^2 \omega } \right)}{2 N}\right) \overset{t \rightarrow \infty}{\rightarrow} 0.
\end{equation}
\end{theorem}

\subsubsection{Our New First-Order SDE for DCSGD }

The following is the \textit{first}-order SDE model of DCSGD and is a straightforward generalization of \citet[Theorem~3.6]{compagnoni2025unbiased} and Remark~\ref{l0l1:rem:NewModels}. Let us consider the stochastic process $ X_t \in \mathbb{R}^{d} $ defined as the solution of
\begin{equation}\label{l0l1:eq:DCSGD_SDE_App_Second}
    d X_t = - \nabla f(X_t) dt + \frac{\eta}{2} \nabla^2 f(X_t) \nabla f(X_t) dt + \sqrt{\frac{\eta}{N}} \sqrt{\Tilde{\Sigma}(X_t)} dW_t,
\end{equation}
where for $\Phi_{\xi_i,\gamma_i}(x) := \mathcal{C}_{\xi_i} \left( \nabla f_{\gamma_i} (x) \right) - \nabla f_{\gamma_i}(x)$ \small
\begin{equation}
    \Tilde{\Sigma}(x) = \frac{1}{ N} \sum_{i=1}^{ N} \left( \E_{\xi_i \gamma_i} \left[ \Phi_{\xi_i,\gamma_i}(x)\Phi_{\xi_i,\gamma_i}(x)^{\top} \right] + \Sigma_i(x) \right).
\end{equation}
\begin{theorem}
    Let $f$ be $(L_0,L_1)$-smooth, the learning rate scheduler $\eta_t$ such that $\phi_t^{(i)} = \int_0^t (\eta_s)^i ds$, $\phi_t^{(1)} \overset{t \rightarrow \infty}{\rightarrow} \infty$, $\frac{\phi_t^{(2)}}{\phi_t^{(1)}} \overset{t \rightarrow \infty}{\rightarrow} 0$, and $\overline{\sigma^2 \omega}\eqdef \frac{1}{N} \sum_{i=1}^{N} \sigma_i^2 \omega_i$. Then, for $0 < \epsilon <1$,
\begin{equation}\label{l0l1:eq:StepDCSGD_App_Second}
    \eta \eta_t < \frac{2 \epsilon}{L_0+L_1 \E \left[\lVert \nabla f(X_t) \rVert_2 \right] + \frac{\overline{\omega} L_0 + d \left(\overline{\sigma^2} + \overline{ \sigma^2 \omega } \right)L_1 +  \overline{\omega} L_1  \E \left[\lVert \nabla f(X_t) \rVert_2 \right]}{N} },
\end{equation}
and for a random time $\Hat{t}$ with distribution $\frac{\eta_t}{\phi_t^{(1)}}$, we have that
\begin{equation}
   \E \left[\lVert \nabla f(X_{\Hat{t}}) \rVert_2^2 \right] \leq \frac{1}{ \phi_t^{(1)} (1-\epsilon)} \left( f(X_0) - f(X_*)  + \phi_t^{(2)} \frac{\eta (L_0+L_1) d}{2 N} \left( \overline{\sigma^2}  +   \overline{ \sigma^2 \omega }  \right) \right) \overset{t \rightarrow \infty}{\rightarrow} 0.
\end{equation}
\end{theorem}
\begin{proof}
Since it holds that $$\E_{\xi_i,\gamma_i} \lVert \left(  \mathcal{C}_{\xi_i} \left( \nabla f_{\gamma_i} (x) \right) - \nabla f(x) \right) \rVert_2^2 \leq  \omega_i \lVert \nabla f(x) \rVert_2^2 + d \sigma_i^2(\omega_i+1),$$ we have that for $\mathcal{O}(\text{Noise}) = \sqrt{\tilde{\Sigma}(X_t)} \nabla f(X_t) d W_t$,
\begin{align}
    d (f(X_t) - f(X_*)) & = - \eta_t \lVert \nabla f(X_t) \rVert_2^2 dt + \frac{\eta \eta_t^2}{2} \left( \nabla f(X_t) \right)^{\top} \nabla^2 f(X_t) \nabla f(X_t) dt + \mathcal{O}(\text{Noise})\\
    & + \frac{\eta \eta_t^2}{2}\frac{ (L_0+L_1\lVert \nabla f(X_t) \rVert_2)}{N} \left(\frac{1}{N} \sum_{i=1}^N  \E_{\xi_i,\gamma_i} \lVert \left(  \mathcal{C}_{\xi_i} \left( \nabla f_{\gamma_i} (x) \right) - \nabla f(x) \right) \rVert_2^2\right) dt \\
    & \leq - \eta_t \lVert \nabla f(X_t) \rVert_2^2 dt + \frac{\eta \eta_t^2}{2} (L_0+L_1\lVert \nabla f(X_t) \rVert) \lVert \nabla f(X_t) \rVert^2 dt +  \mathcal{O}(\text{Noise})\\
    &+ \frac{\eta \eta_t^2}{2}\frac{ (L_0+L_1\lVert \nabla f(X_t) \rVert_2)}{ N} \left(\overline{\omega}\lVert \nabla f(X_t) \rVert_2^2 + \overline{\sigma^2}d  +  d \overline{\sigma^2 \omega} \right) dt.
\end{align}

\textbf{Phase 1:} If $\lVert \nabla f(X_t) \rVert_2 \leq 1$, then we have that
\begin{align}
     d (f(X_t) - f(X_*)) & \leq -\lVert \nabla f(X_t) \rVert_2^2 \left( \eta_t - \frac{\eta_t^2 \eta}{2} (L_0 + L_1) \left( 1 + \frac{  \overline{\omega}}{ N} \right)  \right) dt \\
    & + (\eta_t)^2 \frac{\eta (L_0 + L_1) d }{2 N} \left( \overline{\sigma^2}  +  \overline{ \sigma^2 \omega } \right)dt +  \mathcal{O}(\text{Noise}).
\end{align}
\textbf{Phase 2:} If $\lVert \nabla f(X_t) \rVert_2 >1$, we have that
\begin{align}
    d (f(X_t) - f(X_*)) &  \leq - \eta_t \lVert \nabla f(X_t) \rVert_2^2 dt + \frac{\eta \eta_t^2}{2} (L_0+L_1\lVert \nabla f(X_t) \rVert) \lVert \nabla f(X_t) \rVert^2 dt+  \mathcal{O}(\text{Noise})\\
    &+ (\eta_t)^2\frac{\eta (L_0+L_1\lVert \nabla f(X_t) \rVert_2)}{2 N} \left(\overline{\omega}\lVert \nabla f(X_t) \rVert_2^2 + \overline{\sigma^2}d  +   d \overline{ \sigma^2 \omega }  \right) dt \\
    & \leq -\eta_t \lVert \nabla f(X_t) \rVert_2^2 \left[ 1 - \frac{\eta_t \eta}{2 } \left[ (L_0+L_1\lVert \nabla f(X_t) \rVert_2)\left[1 + \frac{\overline{\omega}}{N}\right] + \frac{d \left(\overline{\sigma^2} + \overline{ \sigma^2 \omega } \right)L_1}{N}  \right] \right] \nonumber\\
    & + \eta_t^2 \frac{\eta L_0 d}{2 N} \left( \overline{\sigma^2}  +   \overline{ \sigma^2 \omega }  \right) +  \mathcal{O}(\text{Noise}).
\end{align}
By taking a worst-case scenario approach, we merge these two bounds into a single one. With arguments that follow the same steps we detailed in the proof of Theorem~\ref{l0l1:thm:DSGD_App}, we have that for $0<\epsilon <1$, we have that if
\begin{equation}
    \eta \eta_t < \frac{2 \epsilon}{L_0+L_1\lVert \nabla f(X_t) \rVert_2 + \frac{\overline{\omega} L_0 + d \left(\overline{\sigma^2} + \overline{ \sigma^2 \omega } \right)L_1 +  \overline{\omega} L_1  \lVert \nabla f(X_t) \rVert_2}{N} },
\end{equation}
by integrating over time and by the Law of the Unconscious Statistician, we have that
\begin{equation}
   \E \left[\lVert \nabla f(X_{\Hat{t}}) \rVert_2^2 \right] \leq \frac{1}{ \phi_t^{(1)} (1-\epsilon)} \left( f(X_0) - f(X_*)  + \phi_t^{(2)} \frac{\eta (L_0+L_1) d}{2 N} \left( \overline{\sigma^2}  +   \overline{ \sigma^2 \omega }  \right) \right) \overset{t \rightarrow \infty}{\rightarrow} 0,
\end{equation}
where $\Hat{t}$, is a random time with distribution $\frac{\eta_{\Hat{t}}}{\phi_t^{(1)}}$.

Finally, for practical reasons, we leverage the distributed setting to tighten the requirements on the learning rate scheduler to make it experimentally viable, and rather require
\begin{equation}
    \eta \eta_t < \frac{2 \epsilon}{L_0+L_1 \E \left[\lVert \nabla f(X_t) \rVert_2 \right] + \frac{\overline{\omega} L_0 + d \left(\overline{\sigma^2} + \overline{ \sigma^2 \omega } \right)L_1 +  \overline{\omega} L_1  \E \left[\lVert \nabla f(X_t) \rVert_2 \right]}{N} }.
\end{equation}
\end{proof}

Finally, one can generalize this result to cover the $(\sigma_0^2,\sigma_1^2)$-Variance.

\begin{theorem}
    Let $f$ be $(L_0,L_1)$-smooth, $ \max(\Sigma_i(x)) < \sigma_{0,i}^2 + \sigma_{1,i}^2 \lVert \nabla f(x) \rVert_2^2$, the  learning rate scheduler $\eta_t$ such that $\phi_t^{(i)} = \int_0^t (\eta_s)^i ds$, $\phi_t^{(1)} \overset{t \rightarrow \infty}{\rightarrow} \infty$, $\frac{\phi_t^{(2)}}{\phi_t^{(1)}} \overset{t \rightarrow \infty}{\rightarrow} 0$,  $\overline{\sigma_0^2}\eqdef \frac{1}{N} \sum_{i=1}^{N} \sigma_{0,i}^2$, $\overline{\sigma_1^2}\eqdef \frac{1}{N} \sum_{i=1}^{N} \sigma_{1,i}^2$,  $\overline{\sigma_0^2 \omega}\eqdef \frac{1}{N} \sum_{i=1}^{N} \sigma_{0,i}^2 \omega_i$, and $\overline{\sigma_1^2 \omega}\eqdef \frac{1}{N} \sum_{i=1}^{N} \sigma_{1,i}^2 \omega_i$. Then, for $0 < \epsilon <1$,
\begin{equation}
    \eta \eta_t < \frac{2 \epsilon}{ L_0 + L_1 \E\left[\lVert \nabla f(X_t) \rVert_2 \right] +  \frac{L_0(\overline{\omega} + d (\overline{\sigma_1^2 \omega} + \overline{\sigma_1^2})) +  L_1 d\left(\overline{\sigma_0^2}  +  \overline{ \sigma_0^2 \omega } \right) +  L_1(\overline{\omega} + d(\overline{\sigma_1^2 \omega} + \overline{\sigma_1^2}))   \E\left[\lVert \nabla f(X_t) \rVert_2 \right]}{N}   },
\end{equation}
and for a random time $\Hat{t}$ with distribution $\frac{\eta_t}{\phi_t^{(1)}}$, we have that
\begin{equation}
   \E \left[\lVert \nabla f(X_{\Hat{t}}) \rVert_2^2 \right] \leq \frac{1}{(1-\epsilon) \phi_t^{(1)}} \left( f(X_0) - f(X_*)  + \phi_t^{(2)} \frac{\eta (L_0+L_1)d(\overline{\sigma_0^2} + \overline{\sigma_0^2 \omega})}{2 N}\right) \overset{t \rightarrow \infty}{\rightarrow} 0.
\end{equation}
\end{theorem}

\subsection{Distributed SignSGD}

\subsubsection{First Order SDE}

The following is the \textit{first}-order SDE model of DSignSGD \citet[Theorem~3.10]{compagnoni2025unbiased}. Let us consider the stochastic process $ X_t \in \mathbb{R}^{d} $ defined as the solution of

\begin{equation}\label{l0l1:eq:DSignSGD_SDE}
   d X_t = - \frac{1}{N} \sum_{i=1}^{N} \left( 1 - 2 \mathbb{P}(\nabla f_{\gamma_i} (X_t) <0) \right) dt + \sqrt{\frac{\eta}{N}}\sqrt{\overline{\Sigma}(X_t)} dW_t.
\end{equation}
where
\begin{equation}\label{l0l1:eq:DSignSGD_CovMatr}
    \overline{\Sigma}(X_t) := \frac{1}{N} \sum_{i=1}^{N} \overline{\Sigma_i}(X_t),
\end{equation}
and  $ \overline{\Sigma_i}(x) = \E[\xi_{\gamma_i}(x)\xi_{\gamma_i}(x)^\top]$ where $\xi_{\gamma_i}(x):= \sign (\nabla f_{\gamma_i}(x)) - 1 + 2 \mathbb{P}(\nabla f_{\gamma_i}(x)<0)$ the noise in the sample $ \sign \left(\nabla f_{\gamma_i}(x) \right)$.

\begin{corollary}[Corollary C.10 in \cite{compagnoni2025unbiased}]\label{l0l1:thm:DSignSGD_Theorem_Student_App}
If the stochastic gradients are $\nabla f_{\gamma_i}(x) = \nabla f(x) +  \sqrt{\Sigma_i} Z_i$ such that $Z_i \sim t_{\nu}(0, I_d) $ does not depend on $x$, $\nu$ are the degrees of freedom, and scale matrices $\Sigma_i= \diag(\sigma_{1,i}^2, \cdots, \sigma_{d,i}^2)$. Then, the SDE of DSignSGD is
\begin{equation}\label{l0l1:eq:SDE_HSignSGD_Full_App}
    d X_t = - \frac{2}{N} \sum_{i=1}^{N} \Xi_{\nu} \left( \Sigma_i^{-\frac{1}{2}} \nabla f(X_t) \right) dt + \sqrt{\frac{\eta}{N}}\sqrt{\Tilde{\Sigma}(X_t)} dW_t.
\end{equation}
where $\Xi_{\nu}(x)$ is defined as $\Xi_{\nu}(x) := x \frac{\Gamma\left(\frac{\nu+1}{2}\right)}{\sqrt{\pi \nu} \Gamma\left(\frac{\nu}{2}\right)}{ }_2 F_1\left(\frac{1}{2}, \frac{\nu+1}{2} ; \frac{3}{2} ;-\frac{x^2}{\nu}\right)$, ${ }_2 F_1\left(a, b;c; x\right)$ is the hypergeometric function, and
\begin{equation}
    \Tilde{\Sigma}(X_t) := I_d -  \frac{4}{N}\sum_{i=1}^{N}  \left(\Xi_{\nu} \left( \Sigma_i^{-\frac{1}{2}} \nabla f(X_t) \right) \right)^2.
\end{equation}
\end{corollary}

\paragraph{\textbf{Remark (Beyond Student's $t$ noise).}} We specialize our analysis to the Student's $t$ noise to obtain a closed-form expression for the scalar function $\Xi_\nu$ governing the drift of the DSignSGD model (and hence explicit constants $M_\nu,\ell_\nu$). More generally, the same SDE construction applies to any coordinate-wise symmetric noise with an absolutely continuous density: the drift depends on the one-dimensional CDF through $\Xi(x)\coloneqq F(x)-\tfrac12$, and the constants in the stability bound can be defined as $M\coloneqq\sup_x \Xi'(x)$ and $\ell\coloneqq 2\Xi'(0)$ whenever these quantities are finite. The Student's $t$ family is a convenient heavy-tailed instantiation that also covers regimes with undefined mean (e.g., $\nu\le 1$).

\begin{theorem}\label{l0l1:thm:sign_1}
    Let $f$ be $(L_0,L_1)$-smooth, $\eta_t$ a  learning rate scheduler such that $\phi_t^{(i)} = \int_0^t (\eta_s)^i ds$, $\phi_t^{(1)} \overset{t \rightarrow \infty}{\rightarrow} \infty$, $\frac{\phi_t^{(2)}}{\phi_t^{(1)}} \overset{t \rightarrow \infty}{\rightarrow} 0$, $\Sigma_i \leq \sigma_{\text{max}, i}^2$, $\sigma_{\mathcal{H},1}$ be the harmonic mean of $\{\sigma_{\text{max}, i} \}$, and $\ell_{\mathbf{\nu}}:= 2\Xi_{\nu}^{'}(0)>0$ a constant. Then, for a scheduler $\eta \eta_t < \frac{2 N \ell_{\nu}}{\sigma_{\mathcal{H},1} d L_1}$ and a random time $\Tilde{t}$ with distribution $\frac{\eta_t \ell_{\nu} \sigma_{\mathcal{H},1}^{-1} - \eta_t^2 \frac{\eta L_1 d}{2 N}}{\phi_t^{(1)} \ell_{\nu} \sigma_{\mathcal{H},1}^{-1} - \phi_t^{(2)} \frac{\eta L_1 d}{2 N}}$, we have that
    \begin{equation}
         \E \lVert \nabla f\left(X_{\Tilde{t}}\right)\rVert_2^2 \leq \frac{ 1}{\phi_t^{(1)} \ell_{\nu} \sigma_{\mathcal{H},1}^{-1} - \phi_t^{(2)} \frac{\eta L_1 d}{2 N}} \left( f(X_0) - f(X_*) + \frac{\eta (L_0+L_1) d \phi_t^{(2)}}{2 N} \right) \overset{t \rightarrow \infty}{\rightarrow} 0.
    \end{equation}
\end{theorem}

\begin{proof}
By Itô's Lemma on $f(X_t) - f(X_*)$, we have that for $\mathcal{O}(\text{Noise}) = \sqrt{\Bar{\Sigma}(X_t)} \nabla f(X_t) d W_t$,
\begin{align}
    d(f(X_t) - f(X_*)) & \leq - \ell_{\nu} \sigma_{\mathcal{H},1}^{-1} \eta_t \lVert \nabla f(X_t) \rVert_2^2 dt  + \frac{\eta \eta_t^2 d}{2 N} (L_0 + L_1 \lVert \nabla f(X_t) \rVert_2 ) dt +  \mathcal{O}(\text{Noise})
\end{align}
\textbf{Phase 1: } $\lVert \nabla f(X_t) \rVert_2 \leq 1$:
\begin{align}
    d(f(X_t) - f(X_*)) & \leq - \ell_{\nu} \sigma_{\mathcal{H},1}^{-1} \eta_t \lVert \nabla f(X_t) \rVert_2^2 dt  + \frac{\eta \eta_t^2 d}{2 N} (L_0 + L_1  ) dt +  \mathcal{O}(\text{Noise}).
\end{align}
\textbf{Phase 2: } $\lVert \nabla f(X_t) \rVert_2 > 1$:
\begin{align}
    d(f(X_t) - f(X_*)) & \leq - \ell_{\nu} \sigma_{\mathcal{H},1}^{-1} \eta_t \lVert \nabla f(X_t) \rVert_2^2 dt  + \frac{\eta \eta_t^2 d L_1 \lVert \nabla f(X_t) \rVert_2^2}{2 N} + \frac{\eta \eta_t^2 d L_0}{2 N}  dt +  \mathcal{O}(\text{Noise}).
\end{align}
By taking the worst case of these two phases, we have that
\begin{align}
    d(f(X_t) - f(X_*)) & \leq - \ell_{\nu} \sigma_{\mathcal{H},1}^{-1} \eta_t \lVert \nabla f(X_t) \rVert_2^2 dt + \frac{\eta \eta_t^2 d L_1 \lVert \nabla f(X_t) \rVert_2^2}{2 N} dt + \frac{\eta \eta_t^2 d}{2 N} (L_0 + L_1  ) dt +  \mathcal{O}(\text{Noise}).
\end{align}
With arguments that follow the same steps we detailed in the proof of Theorem~\ref{l0l1:thm:DSGD_App}, we have that
\begin{equation}
     \E \lVert \nabla f\left(X_{\Tilde{t}}\right)\rVert_2^2 \leq \frac{ 1}{\phi_t^{(1)} \ell_{\nu} \sigma_{\mathcal{H},1}^{-1} - \phi_t^{(2)} \frac{d \eta L_1}{2 N}} \left( f(X_0) - f(X_*) + \frac{\eta (L_0+L_1)  d \phi_t^{(2)}}{2 N} \right) \overset{t \rightarrow \infty}{\rightarrow} 0.
\end{equation}
\end{proof}

\subsubsection{Our New First-Order SDE for DSignSGD}

The following is the \textit{first}-order SDE model of DSignSGD and is a straightforward generalization of Corollary C.10 in \cite{compagnoni2025unbiased} and Remark~\ref{l0l1:rem:NewModels}. We observe that $\Xi_{\nu}^{'}(x)$ is bounded by the positive finite constant $M_{\nu}$.
\begin{align}\label{l0l1:eq:SDE_HSignSGD_Full_App_SO}
    d X_t & = - \frac{2}{N} \sum_{i=1}^{N} \Xi_{\nu} \left( \Sigma_i^{-\frac{1}{2}} \nabla f(X_t) \right) dt \nonumber \\
    & + \frac{\eta}{N} \sum_{i=1}^{N} \Sigma_i^{-\frac{1}{2}} \nabla^2 f(X_t) \left(  \Xi_{\nu}^{'} \left( \Sigma_i^{-\frac{1}{2}} \nabla f(X_t) \right) \circ \Xi_{\nu} \left( \Sigma_i^{-\frac{1}{2}} \nabla f(X_t) \right)\right) dt \nonumber \\
    & + \sqrt{\frac{\eta}{N}}\sqrt{\Tilde{\Sigma}(X_t)} dW_t.
\end{align}

\begin{theorem}\label{l0l1:thm:DSignSGD_App}
    Let $f$ be $(L_0,L_1)$-smooth, $\Sigma_i \leq \sigma_{\text{max}, i}^2$, $\sigma_{\mathcal{H},1}$ be the harmonic mean of $\{\sigma_{\text{max}, i} \}$, $M_{\nu}:=\sup \{\Xi_{\nu}^{'}(x)\}>0$ and $\ell_{\mathbf{\nu}}:=2\Xi_{\nu}^{'}(0)>0$ constants, and $K \eqdef \left(\frac{L_1}{2 N} + \frac{(L_0+L_1)\sigma_{\mathcal{H},1}^{-1} M_{\nu}}{\sqrt{d}}\right)$. Then, for a scheduler $\eta \eta_t <\frac{\ell_{\nu} K^{-1}}{\sigma_{\mathcal{H},1} d} $ and a random time $\Tilde{t}$ with distribution $\frac{\eta_t \ell_{\nu} \sigma_{\mathcal{H},1}^{-1} - \eta_t^2 K}{\phi_t^{(1)} \ell_{\nu} \sigma_{\mathcal{H},1}^{-1} - \phi_t^{(2)} K}$, we have that
\begin{equation}
     \E \lVert \nabla f\left(X_{\Tilde{t}}\right)\rVert_2^2 \leq \frac{ 1}{\phi_t^{(1)} \ell_{\nu} \sigma_{\mathcal{H},1}^{-1} - \phi_t^{(2)} K} \left( f(X_0) - f(X_*) + \phi_t^{(2)} \eta (L_0+L_1)d \left( \frac{1}{2 N} + \frac{M_{\nu}}{\sigma_{\mathcal{H},1} \sqrt{d}} \right) \right) \overset{t \rightarrow \infty}{\rightarrow} 0.
\end{equation}
\end{theorem}
\begin{proof}
By Itô's Lemma on $f(X_t) - f(X_*)$, we have that {for $\mathcal{O}(\text{Noise}) = \sqrt{\Bar{\Sigma}(X_t)} \nabla f(X_t) d W_t$},
\begin{align}
    d(f(X_t) - f(X_*)) & \leq - \ell_{\nu} \sigma_{\mathcal{H},1}^{-1} \eta_t \lVert \nabla f(X_t) \rVert_2^2 dt + \eta \eta_t^2 \sigma_{\mathcal{H},1}^{-1} (L_0 + L_1 \lVert \nabla f(X_t) \rVert_2 ) M_{\nu} \lVert \nabla f(X_t) \rVert_1 dt \\
    & + \frac{\eta \eta_t^2 d}{2 N} (L_0 + L_1 \lVert \nabla f(X_t) \rVert_2 ) dt +  \mathcal{O}(\text{Noise}).
\end{align}
\textbf{Phase 1: } $\lVert \nabla f(X_t) \rVert_2 \leq 1$:
\begin{align}
    d(f(X_t) - f(X_*)) & \leq - \ell_{\nu} \sigma_{\mathcal{H},1}^{-1} \eta_t \lVert \nabla f(X_t) \rVert_2^2 dt + \eta \eta_t^2 \sigma_{\mathcal{H},1}^{-1} (L_0 + L_1  ) M_{\nu} \sqrt{d} dt \\
    & + \frac{\eta \eta_t^2 d}{2 N} (L_0 + L_1  ) dt +  \mathcal{O}(\text{Noise}).
\end{align}
\textbf{Phase 2: } $\lVert \nabla f(X_t) \rVert_2 > 1$: Since $\lVert \nabla f(X_t) \rVert_1 < \sqrt{d}\lVert \nabla f(X_t) \rVert_2 < \sqrt{d} \lVert \nabla f(X_t) \rVert_2^2$, we have that
\begin{align}
    d(f(X_t) - f(X_*)) & \leq - \ell_{\nu} \sigma_{\mathcal{H},1}^{-1} \eta_t \lVert \nabla f(X_t) \rVert_2^2 dt + \eta \eta_t^2 \sigma_{\mathcal{H},1}^{-1} (L_0 + L_1  ) M_{\nu} \sqrt{d} \lVert \nabla f(X_t) \rVert_2^2 dt \\
    & + \frac{\eta \eta_t^2 d L_1 \lVert \nabla f(X_t) \rVert_2^2}{2 N} + \frac{\eta \eta_t^2 d L_0}{2 N}  dt +  \mathcal{O}(\text{Noise}).
\end{align}
By taking the worst case of these two phases, we have that
\begin{align}
    d(f(X_t) - f(X_*)) & \leq - \ell_{\nu} \sigma_{\mathcal{H},1}^{-1} \eta_t \lVert \nabla f(X_t) \rVert_2^2 dt + \eta \eta_t^2 \sigma_{\mathcal{H},1}^{-1} (L_0 + L_1  ) M_{\nu} \sqrt{d} \lVert \nabla f(X_t) \rVert_2^2 dt \\
    & + \frac{\eta \eta_t^2 d L_1 \lVert \nabla f(X_t) \rVert_2^2}{2 N} dt + \eta \eta_t^2(L_0+L_1)d \left( \frac{1}{2 N} + \frac{M_{\nu}}{\sigma_{\mathcal{H},1} \sqrt{d}} \right)  dt +  \mathcal{O}(\text{Noise}).
\end{align}
With arguments that follow the same steps we detailed in the proof of Theorem~\ref{l0l1:thm:DSGD_App}, we have that
\begin{equation}
     \E \lVert \nabla f\left(X_{\Tilde{t}}\right)\rVert_2^2 \leq \frac{ 1}{\phi_t^{(1)} \ell_{\nu} \sigma_{\mathcal{H},1}^{-1} - \phi_t^{(2)} K} \left( f(X_0) - f(X_*) + \phi_t^{(2)} \eta (L_0+L_1)d \left( \frac{1}{2 N} + \frac{M_{\nu}}{\sigma_{\mathcal{H},1} \sqrt{d}} \right) \right) \overset{t \rightarrow \infty}{\rightarrow} 0.
\end{equation}
\end{proof}

\subsection{Limitations}
\label{sec:limitations}

Our analysis focuses on \emph{homogeneous} client distributions to isolate the effects of noise, compression, and adaptivity without the additional complexity of data heterogeneity. Our implementation-oriented normalization discussion also assumes a server-aggregated topology, in which a central server collects client updates and can aggregate a scalar norm estimate. Fully decentralized topologies are outside the scope of this work and would require separate communication and estimation mechanisms. Extending the results to heterogeneous settings---where clients may have different tail indices, variance structures, or asymmetric noise distributions---is an important direction for future work. We also restrict attention to \emph{unbiased} and \emph{signed} gradient compression, while many practical distributed optimizers employ general \emph{biased} compressors or use \emph{error-feedback} mechanisms to recover convergence guarantees. Extending our SDE framework to these settings would require augmenting the continuous-time state with the error-feedback memory, or introducing suitable bias-correction terms in the drift.

Additionally, we focus on finite-sum minimization, as is common in the SDE literature for stochastic optimization~\citep{jastrzkebski2017three}, and do not tackle questions related to generalization~\citep{smith2020sde}.

Finally, our contribution is intentionally foundational: rather than proposing new optimizers, we build a rigorous, unified framework that captures the joint effects of noise, compression, and adaptivity for distributed methods under $(L_0,L_1)$-smoothness. We view this work as a basis for future extensions (e.g., heterogeneous clients, error-feedback, and general biased compressors) and for subsequent analyses that further systematize large-scale stochastic optimization.

\section{Experiments}\label{l0l1:sec:Exper}

Our experiments are intentionally minimalistic: They are designed to validate the fidelity of the derived insights and to illustrate the qualitative phenomena predicted by our theory, rather than to benchmark performance on specific tasks. This aligns with the theoretical nature of our contribution.

\subsection{DCSGD - Figure~\ref{l0l1:fig:InsightValidation} - (Left Column)}

We optimize $f(x) = \frac{\sum_{j=1}^{1000}(x_j)^4}{4}$ as we inject Gaussian noise with mean $0$ and variance $\sigma^2 \lVert \nabla f(x) \rVert_2^2$ on the gradient. The learning rate is $\eta = 0.1$, $\sigma = 0.1$, we use \textit{random sparsification} with $\omega\in\{4,8,16 \}$, and we average over $1000$ runs. In the top figure, we use no scheduler, while in the bottom one we use a scheduler as per Eq.~\ref{l0l1:eq:StepDCSGD_UV}.

\begin{figure}[ht!]
   \hspace{.2cm}
    {\includegraphics[width=0.48\linewidth]{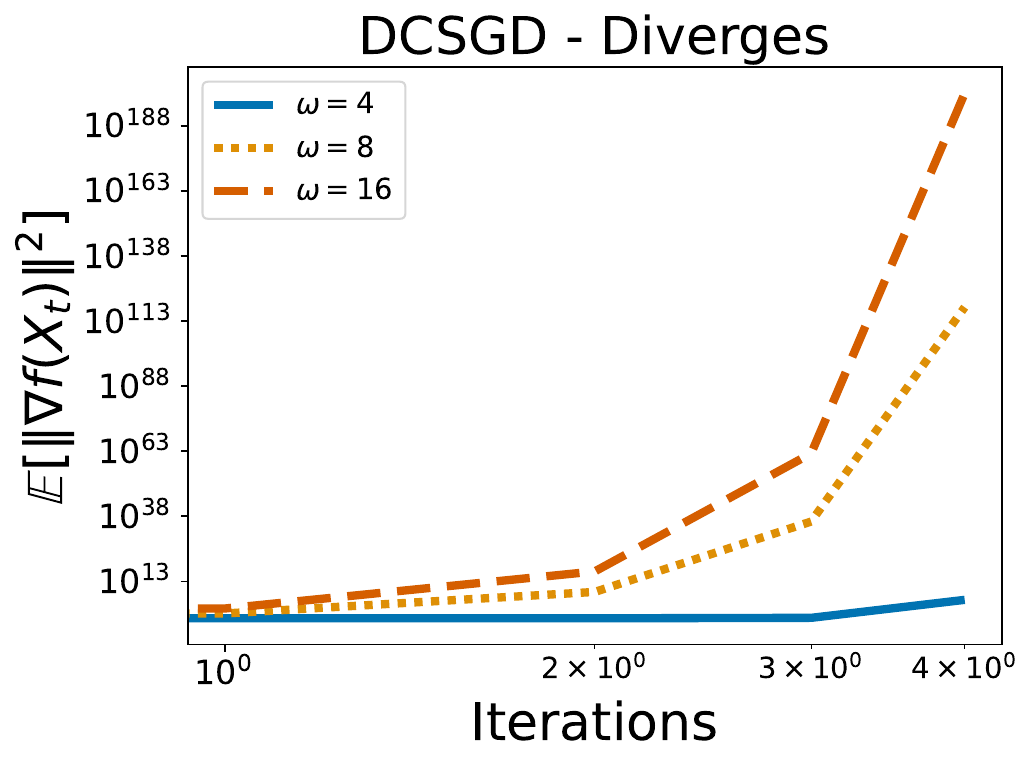} }%
    {\includegraphics[width=0.47\linewidth]{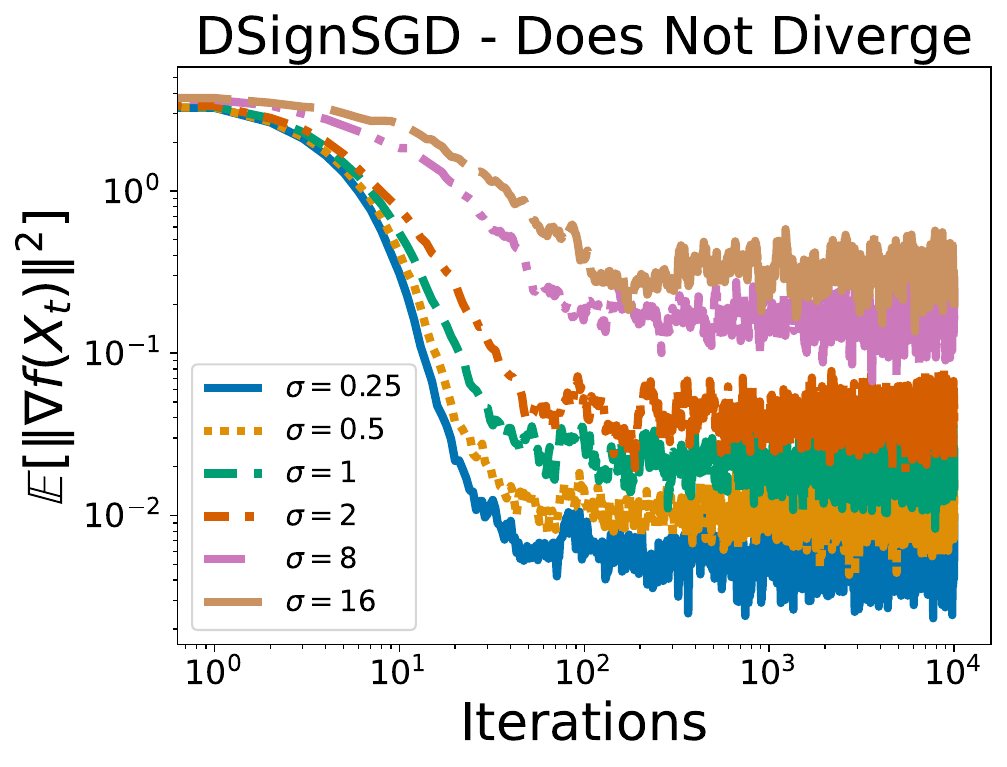} } \\
    \vspace{-0.2cm}
    {\includegraphics[width=0.48\linewidth]{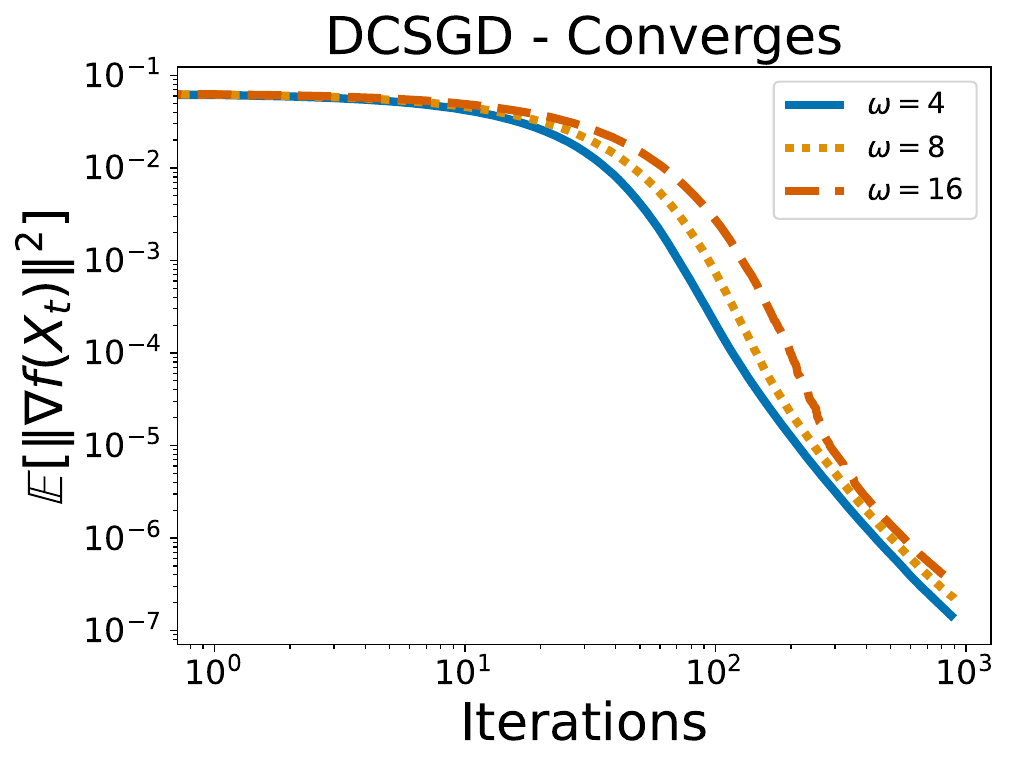} }%
    {\includegraphics[width=0.48\linewidth]{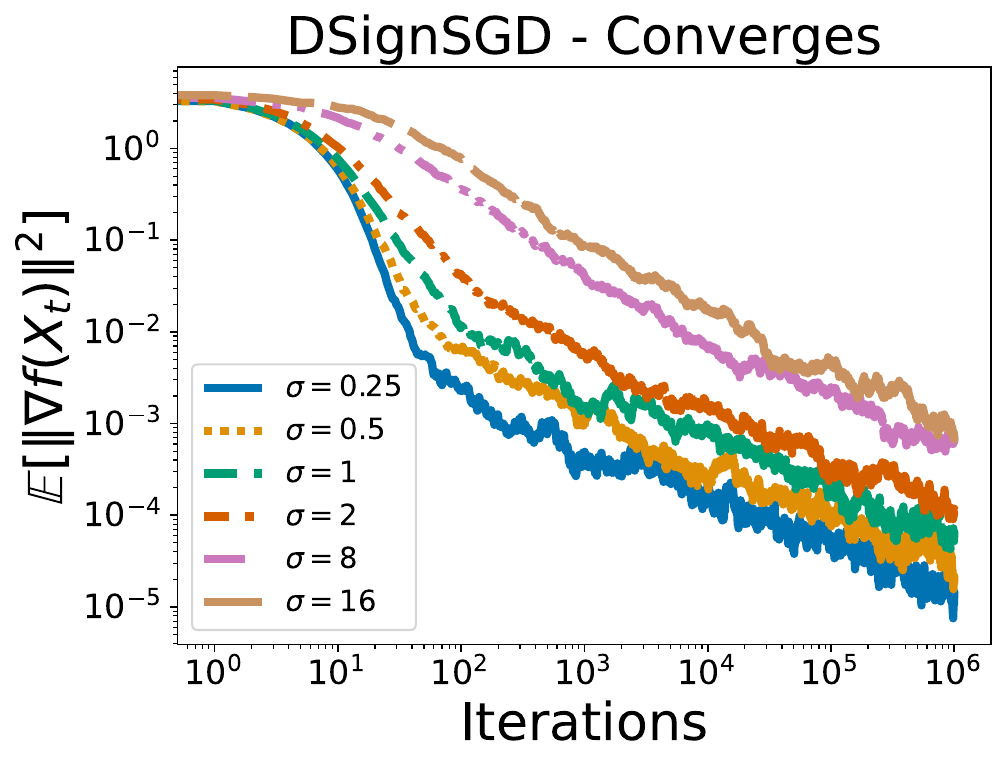} }
    \centering
    \caption{We optimize $f(x) = \frac{\sum_{j=1}^{1000}(x_j)^4}{4}$ with batch noise of variance $\sigma^2 \lVert \nabla f(x) \rVert_2^2$ and use \textit{Random Sparsification} for different compression rates $\omega$: as per Theorem~\ref{l0l1:thm:DCSGD_2}, DCSGD diverges faster and faster for larger values of $\omega$ when the normalization proposed in Eq.~\ref{l0l1:eq:StepDCSGD_UV} \textbf{is not employed} (Top-Left) but always converges if it \textbf{is employed} (Bottom-Left).  We optimize $f(x) = \frac{x^4}{4}$ with batch noise of \textbf{unbounded expected value} and for different \textit{scale parameters} $\sigma$: DSignSGD does not converge to $0$ \textit{without} a proper learning rate scheduler as prescribed by Theorem~\ref{l0l1:thm:sign} (Top-Right), but does converge \textit{with} (Bottom-Right). See Appendix~\ref{l0l1:sec:Exper} for all implementation details.}%
    \label{l0l1:fig:InsightValidation}%
\end{figure}

\subsection{DSignSGD - Figure~\ref{l0l1:fig:InsightValidation} - (Right Column)}

We optimize $f(x) = \frac{x^4}{4}$ as we inject student's t noise with $\nu=1$ and scale parameters $\sigma$ on the gradient. The learning rate is $\eta = 0.1$, $\sigma \in \{0.25,0.5,1,2,8,16\}$, and we average over $10000$ runs. In the top figure, we use no scheduler, while in the bottom one we use a scheduler as per Theorem~\ref{l0l1:thm:sign}, e.g., $\eta_t = \frac{1}{\sqrt{t+1}}$.

\subsection{Experiments on a MLP (Figure~\ref{l0l1:fig:InsightValidation_MLP})}

\paragraph{Architecture, data, and metric.} We consider fully connected neural network $h_{\theta}: \R^{20} \to \R$ with a single hidden layer of width $64$ and ReLU activation. The network has the form
\begin{equation}
h_{\theta}(x) = W_2 \,\phi(W_1 x + b_1) + b_2,
\end{equation}
where $W_1 \in \R^{64 \times 20}$, $W_2 \in \R^{1 \times 64}$, $b_1 \in \R^{64}$, $b_2 \in \R$, and $\phi$ denotes the ReLU activation. We collect all parameters into a single vector $\theta \in \R^{d}$. The loss is the mean squared error
\begin{equation}
f(\theta)
=
\frac{1}{n}\sum_{i=1}^n \bigl(h_{\theta}(x_i) - y_i\bigr)^2,
\end{equation}
with a fixed dataset of $n = 4096$ examples. Inputs are $x_i \in \R^{20}$ sampled as $x_i \sim \mathcal N(0, I_{20})$, and labels are generated from a linear teacher
\begin{equation}
y_i = x_i^{\top} w_\star + \varepsilon_i,
\qquad
w_\star \sim \mathcal N(0, I_{20}),\quad
\varepsilon_i \sim \mathcal N(0, 0.1^2).
\end{equation}
The dataset $(x_i,y_i)_{i=1}^n$ is sampled once and reused for all methods and repetitions, while the number of clients is $N=8$. At iteration $t$, we compute the full-batch gradient $g_t = \nabla_{\theta} f(\theta_t) \in \R^{d}$ and monitor the quantity
\begin{equation}
\|g_t\|_2^2.
\end{equation}
For each setting, we approximate the expectation by averaging this quantity over multiple independent runs.

\paragraph{Noise injection and compression.} In all experiments, we inject additive Gaussian gradient noise and then apply random sparsification. At each iteration $t$, we sample $Z_t \sim \mathcal N(0, \sigma^2 \|g_t\|_2^2 I_d)$ with $\sigma = 0.1$ and form the noisy gradient $g_t + Z_t$. For a given sparsification probability $p \in \{\frac{4}{5}, \frac{8}{9}, \frac{16}{17}\}$ we draw an i.i.d. mask $m_t \in \{0,1\}^d$ with
\begin{equation}
\mathbb P\bigl[(m_t)_i = 1\bigr] = 1 - p,
\end{equation}
and define the unbiased random sparsifier
\begin{equation}
C_p(v) = \frac{v \odot m_t}{1-p},
\end{equation}
so that $\E[C_p(v)\mid v] = v$. In the plots, we simply label these three compression levels as $\omega \in \{4,8,16\}$, with larger $\omega$ corresponding to more aggressive sparsification (larger $p$).

\paragraph{DCSGD without scheduler.} Here, we use DCSGD with learning rate $\eta = 0.01$, noise level $\sigma = 0.1$, and sparsification probabilities $p \in \{\frac{4}{5}, \frac{8}{9}, \frac{16}{17}\}$. For each value of $p$, we run $T_{\mathrm{div}} = 10$ iterations and repeat the experiment over $n_{\mathrm{runs}}^{\mathrm{div}} = 100$ independent initializations of the MLP. We report the average of $\|g_t\|_2^2$ over these runs as a function of the iteration index.

\paragraph{DCSGD with our scheduler.} Here, we use DCSGD with learning rate $\eta = 0.01$ and use an adaptive scheduler $\eta_t$ as per Eq.~\ref{l0l1:eq:StepDCSGD_UV} where $\sigma_0=0$, and we assume $L_0=L_1=1$, because these constants are not actually known. As before, we use $\sigma = 0.1$ and $p \in \{\frac{4}{5}, \frac{8}{9}, \frac{16}{17}\}$. For each value of $p$, we run $T_{\mathrm{conv}} = 50000$ iterations and repeat the experiment over $n_{\mathrm{runs}}^{\mathrm{conv}} = 5$ independent initializations. We then average $\|g_t\|_2^2$ over these runs.

\paragraph{Normalized SGD with compression.} This experiment provides a baseline where we apply plain Normalized DCSGD, i.e., we normalize the compressed gradient. We use learning rate $\eta = 0.01$, noise level $\sigma = 0.1$, sparsification probabilities $p \in \{\frac{4}{5}, \frac{8}{9}, \frac{16}{17}\}$, and a small constant $\varepsilon = 10^{-8}$ added for numerical stability. The horizon and number of runs are the same as in the convergent DCSGD experiment, that is $T_{\mathrm{conv}} = 50000$ iterations and $n_{\mathrm{runs}}^{\mathrm{conv}} = 5$ independent initializations for each value of $p$. As before, we track and report the averaged trajectories of $\|g_t\|_2^2$.

\paragraph{DSignSGD.} Here, we apply DSignSGD as we inject Student's t noise with $\nu=1$ and scale parameters $\sigma$ on the gradient. The learning rate is $\eta = 0.01$, $\sigma \in \{0.25,0.5,1,2,8,16\}$, and we average over $5$ runs. In the top figure, we use no scheduler, while in the bottom one we use a scheduler as per Theorem~\ref{l0l1:thm:sign}, $\eta_t = \frac{1}{\sqrt{t+1}}$. As before, we track and report the averaged trajectories of $\|g_t\|_2^2$.

\begin{figure}[ht!]
   \hspace{.2cm}
    {\includegraphics[width=0.48\linewidth]{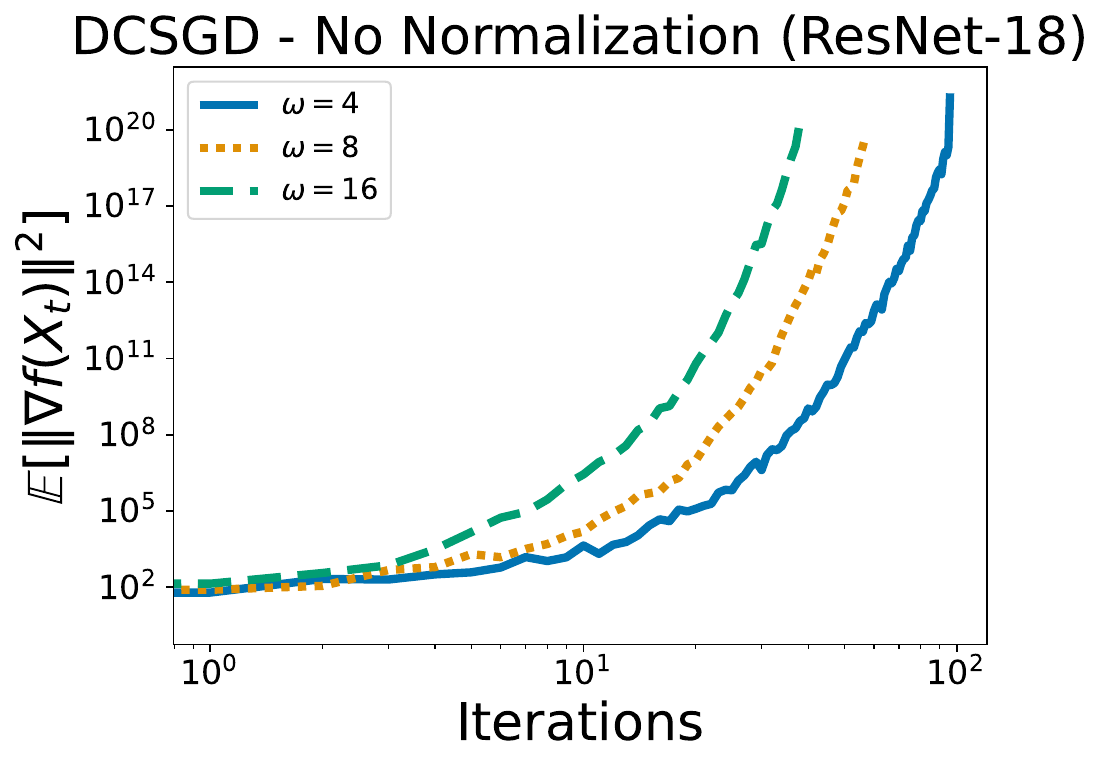} }%
    {\includegraphics[width=0.48\linewidth]{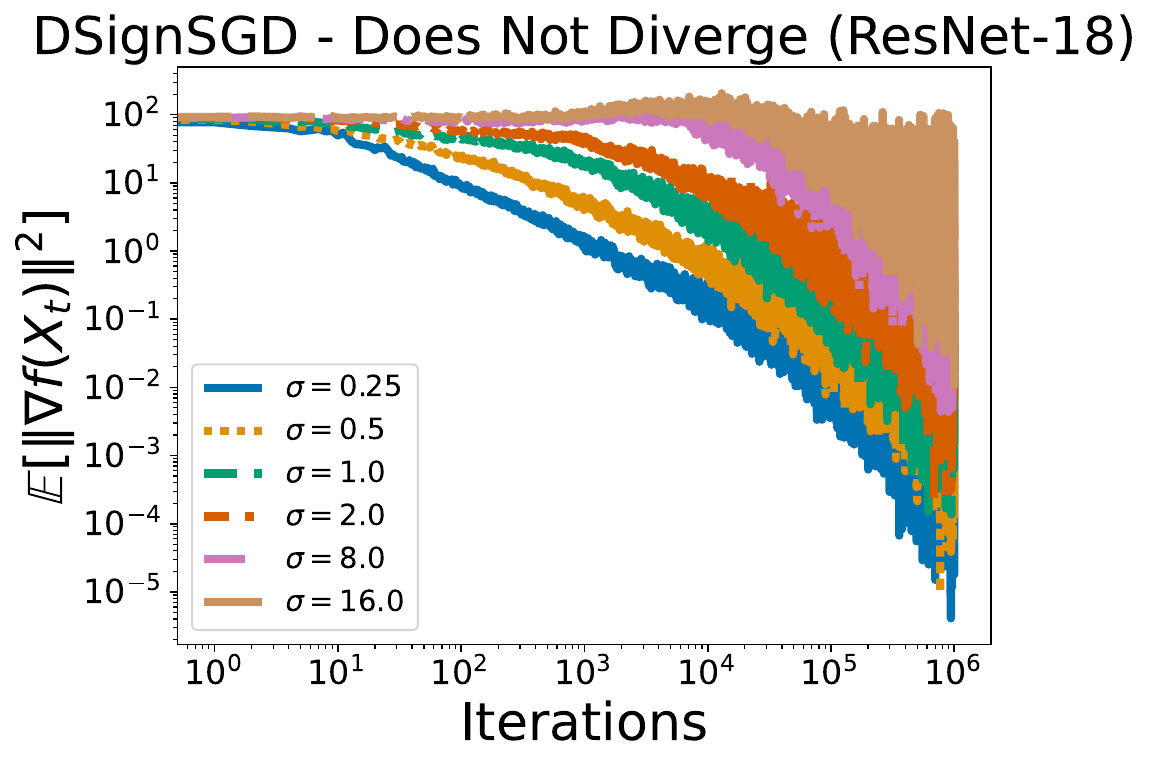} } \\
    \vspace{-0.2cm}
    {\includegraphics[width=0.48\linewidth]{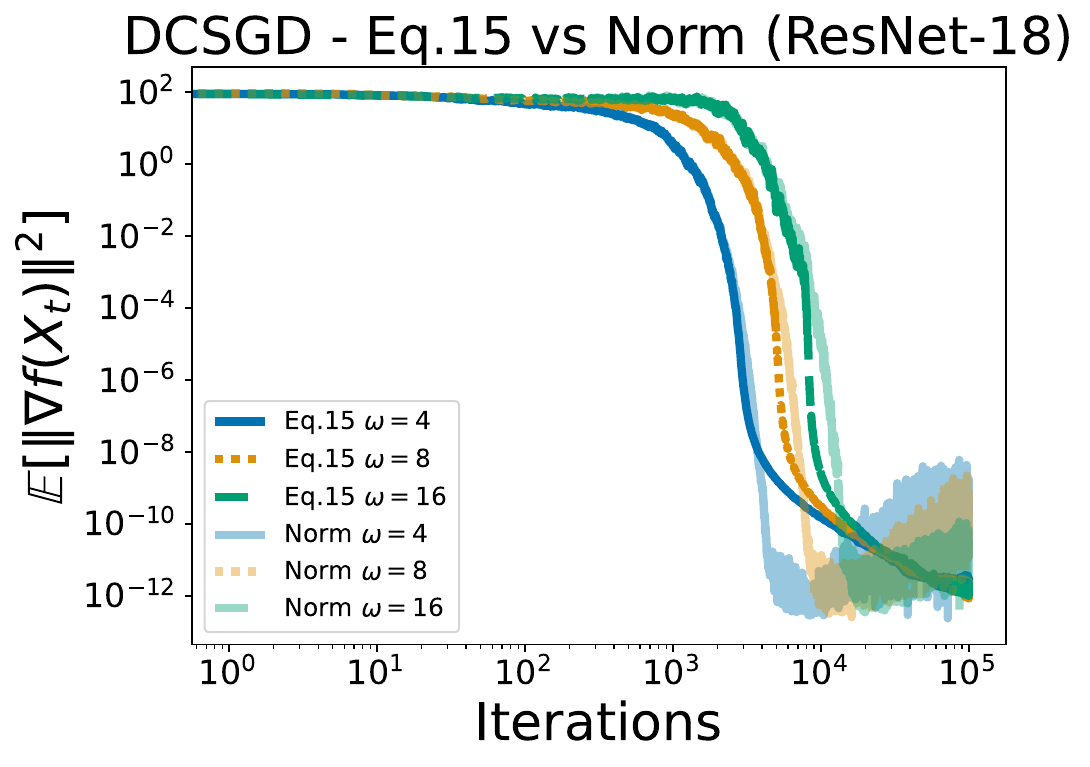} }%
    {\includegraphics[width=0.48\linewidth]{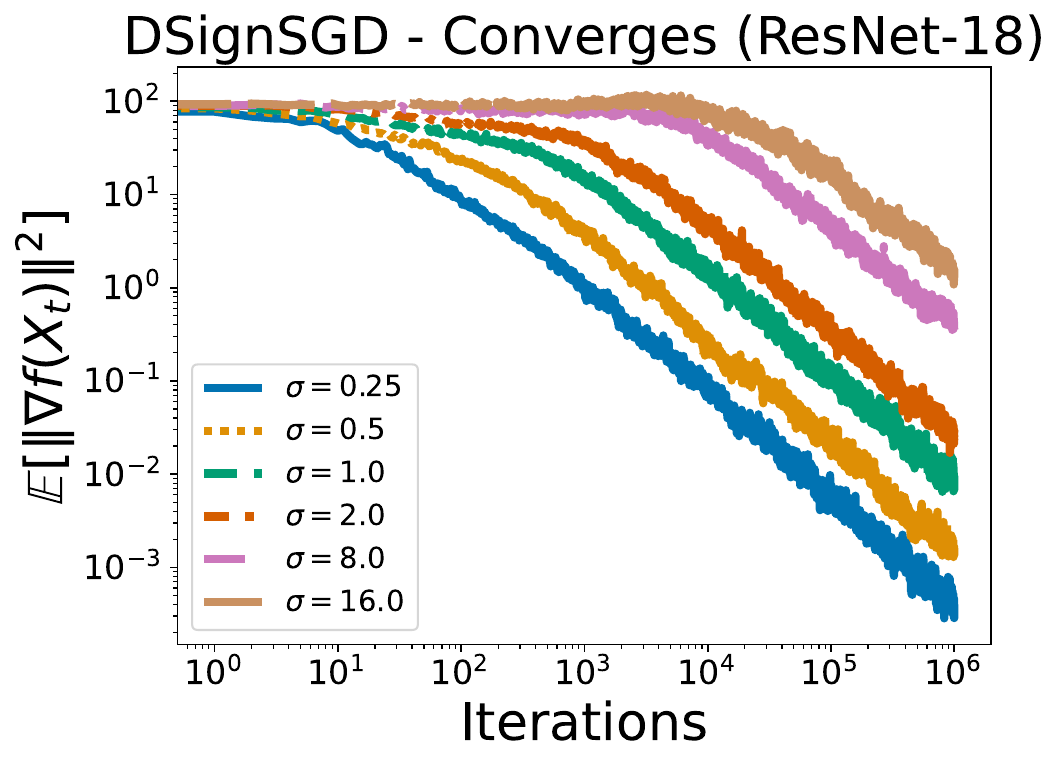} }
    \centering
    \caption{Sanity checks for our stability prescriptions on noisy, compressed ResNet-18 training on CIFAR-10 with $N=8$ clients. For DCSGD with unbiased sparsification, we inject additive Gaussian gradient noise with affine variance $Z_t\sim\mathcal{N}(0,\sigma^2\|g_t\|_2^2 I)$ and then apply random sparsification at compression levels $\omega$. Without any scheduler or normalization, DCSGD becomes unstable and the divergence worsens as $\omega$ increases (Top-Left). Using the adaptive normalization suggested by Thm.~\ref{l0l1:thm:DCSGD_2} through Eq.~\ref{l0l1:eq:StepDCSGD_UV} stabilizes training and yields convergence for all tested $\omega$ (Bottom-Left). We also report a baseline that applies plain Normalized SGD under the same noise and compression, which exhibits a less stable profile. For DSignSGD under heavy-tailed noise, we inject Student's t gradient noise with $\nu=1$ and different scale values $\sigma$. With a constant stepsize, DSignSGD remains stable but does not converge to zero (Top-Right), whereas the diminishing schedule prescribed by Thm.~\ref{l0l1:thm:sign}, here $\eta_t=1/\sqrt{t+1}$, yields convergence across noise scales (Bottom-Right).}
    \label{fig:InsightValidation_ResNet18}
\end{figure}

\begin{figure}[ht!]
   \hspace{.2cm}
    {\includegraphics[width=0.48\linewidth]{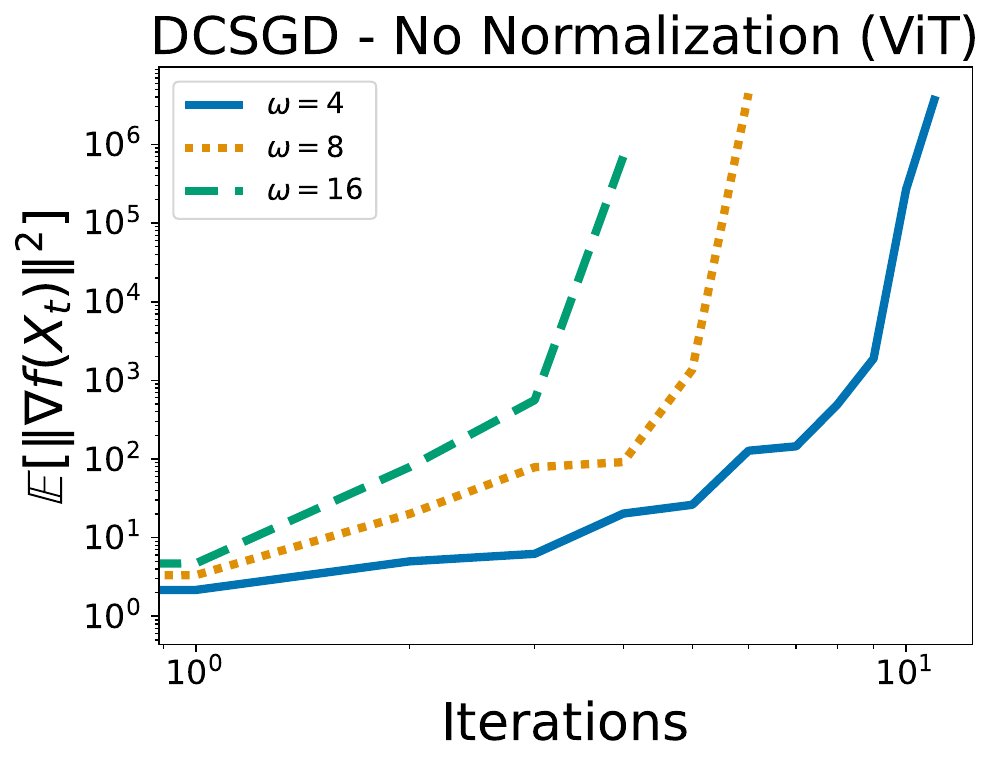} }%
    {\includegraphics[width=0.48\linewidth]{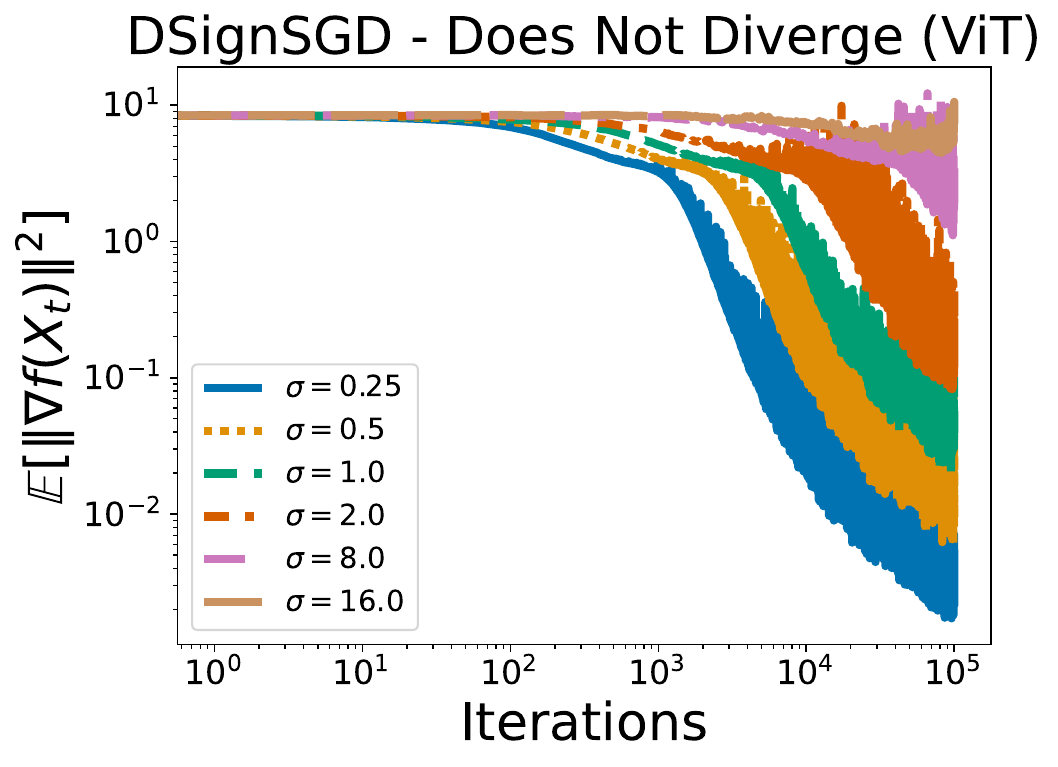} } \\
    \vspace{-0.2cm}
    {\includegraphics[width=0.48\linewidth]{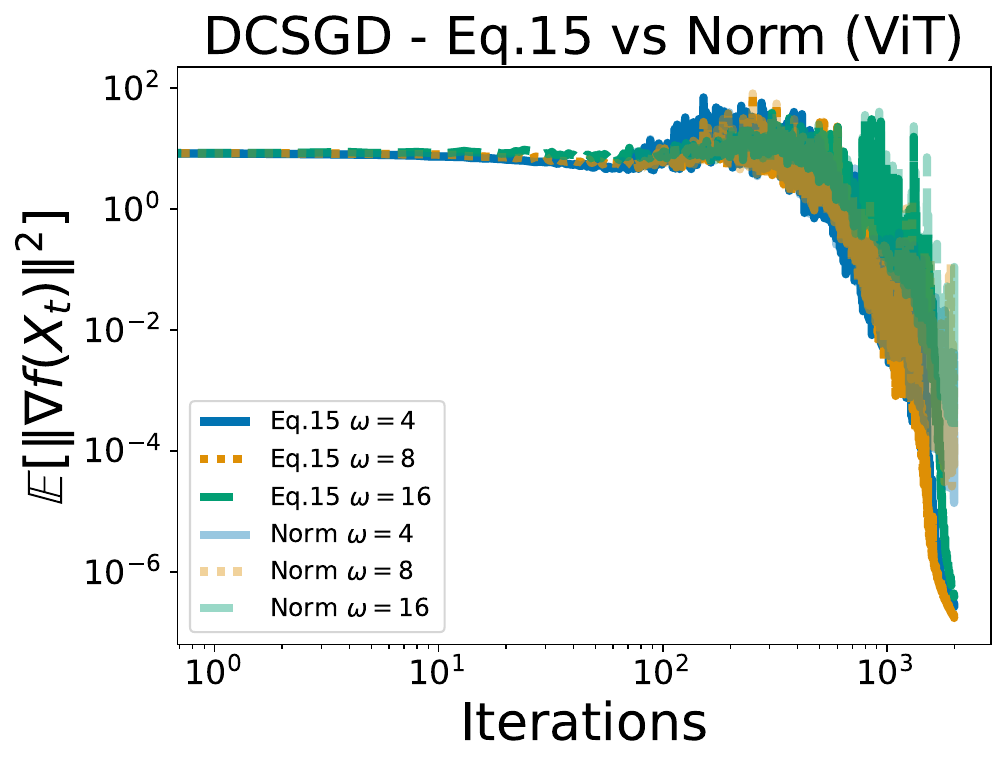} }%
    {\includegraphics[width=0.48\linewidth]{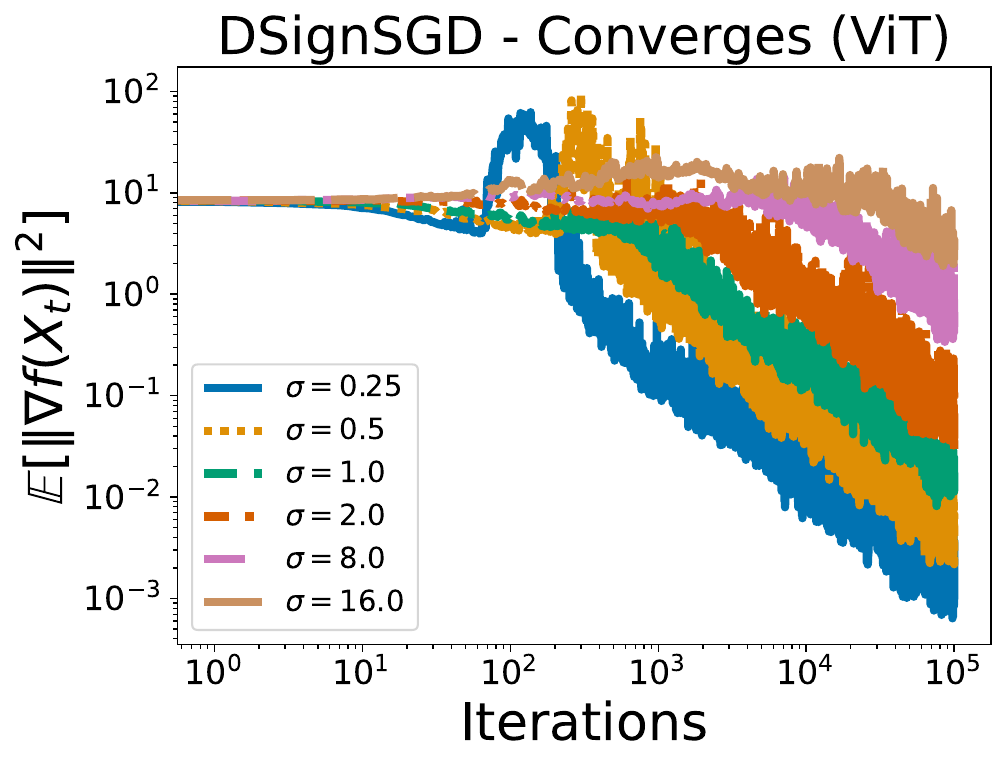} }
    \centering
    \caption{Sanity checks for our stability prescriptions on noisy, compressed ViT training on CIFAR-10 with $N=8$ clients. For DCSGD with unbiased sparsification, we inject additive Gaussian gradient noise with affine variance $Z_t\sim\mathcal{N}(0,\sigma^2\|g_t\|_2^2 I)$ and then apply random sparsification at compression levels $\omega$. Without any scheduler or normalization, DCSGD becomes unstable and the divergence worsens as $\omega$ increases (Top-Left). Using the adaptive normalization suggested by Thm.~\ref{l0l1:thm:DCSGD_2} through Eq.~\ref{l0l1:eq:StepDCSGD_UV} stabilizes training and yields convergence for all tested $\omega$ (Bottom-Left). We also report a baseline that applies plain Normalized SGD under the same noise and compression, which exhibits a less stable profile. For DSignSGD under heavy-tailed noise, we inject Student's t gradient noise with $\nu=1$ and different scale values $\sigma$. With a constant stepsize, DSignSGD remains stable but does not converge to zero (Top-Right), whereas the diminishing schedule prescribed by Thm.~\ref{l0l1:thm:sign}, here $\eta_t=1/\sqrt{t+1}$, yields convergence across noise scales (Bottom-Right).}
    \label{fig:InsightValidation_ViT}
\end{figure}

\subsection{Experiments on ResNet-18 and ViT (Figures~\ref{fig:InsightValidation_ResNet18} and~\ref{fig:InsightValidation_ViT})}
\label{sec:additional_cifar_experiments}

\paragraph{Architecture, data, and metric.}
We complement the MLP experiments with additional sanity checks on ResNet-18 and a simple ViT models trained on CIFAR-10 in a distributed setting with $N=8$ clients. CIFAR-10 is split uniformly across clients, and all curves are averaged over $5$ seeds. As in the previous section, these experiments are not intended as competitive benchmarks. Their goal is to test whether the qualitative mechanisms predicted by the theory persist beyond the synthetic and MLP settings. At iteration $t$, we monitor the squared norm of the gradient,
\begin{equation}
\|g_t\|_2^2,
\end{equation}
and report its averaged trajectory across independent runs.

\paragraph{Noise injection and compression.}
For the DCSGD experiments, we use the same noisy compressed-gradient protocol as in the MLP setting, with Gaussian noise level $\sigma=0.1$ and learning rate $\eta=0.1$. At each iteration $t$, we inject additive Gaussian gradient noise with affine variance,
\begin{equation}
    Z_t \sim \mathcal N(0,\sigma^2\|g_t\|_2^2 I_d),
\end{equation}
and then apply unbiased random sparsification at compression levels $\omega\in\{4,8,16\}$, where larger $\omega$ corresponds to more aggressive sparsification. We compare DCSGD without any scheduler/normalization against DCSGD with the adaptive normalization suggested by Thm.~\ref{l0l1:thm:DCSGD_2} through Eq.~\ref{l0l1:eq:StepDCSGD_UV}. We also report a baseline that applies plain Normalized SGD under the same noise and compression.

\paragraph{DCSGD.}
Without any scheduler or normalization, DCSGD becomes unstable on both ResNet-18 and ViT, and the divergence worsens as the compression level $\omega$ increases. In contrast, using the adaptive normalization prescribed by Eq.~\ref{l0l1:eq:StepDCSGD_UV} stabilizes training and yields convergence for all tested values of $\omega$. The plain Normalized SGD baseline is also stabilized by normalization, but exhibits a less stable profile in these experiments.

\paragraph{DSignSGD.}
For the DSignSGD experiments, we use a learning rate $\eta=0.001$ and inject Student's t gradient noise with $\nu=1$ and scale parameters $\sigma\in\{0.25,0.5,1,2,8,16\}$. With a constant stepsize, DSignSGD remains stable but does not converge to zero. With the diminishing schedule prescribed by Thm.~\ref{l0l1:thm:sign}, namely $\eta_t = 1/\sqrt{t+1}$, DSignSGD converges across the tested noise scales. These results are consistent with the prediction that DSignSGD inherits an implicit normalization from the sign map, whereas DCSGD requires an explicit noise- and compression-dependent normalization to remain stable.

\subsection{Constructive Form of the Normalization Condition}
\label{l0l1:subsec:constructive_adaptivity}

The sufficient conditions for convergence of DCSGD (see Eq.~\ref{l0l1:eq:StepDCSGD_UV}) indicate that the learning rate schedule $\eta \eta_t$ should scale inversely with $\E \lVert \nabla f(X_t)\rVert$. While this may appear abstract, it admits a natural and practical implementation in the distributed setting.

\paragraph{Client-side estimation.} At iteration $t$, each client $i$ already computes a stochastic gradient $\nabla f_{i,\gamma_i}(X_t)$ on a local mini-batch $\gamma_i$. We define the local norm estimate as
\begin{equation}
    \hat{g}_i^t = \lVert\nabla f_{i,\gamma_i}(X_t)\rVert.
\end{equation}
This requires no additional computation beyond what is standard for mini-batch gradient methods.

\paragraph{Server-side aggregation.} The server maintains an estimate of the global gradient norm by averaging the client-side estimates as

\begin{equation}
    \hat{G}_t = \frac{1}{N}\sum_{i=1}^N \hat{g}_i^t,
\end{equation}
which provides a consistent approximation of $\E \lVert \nabla f(X_t)\rVert$.

This construction is intended for the standard server-aggregated distributed setting studied in this paper, where a central server already averages the client updates. It is not meant as a fully decentralized protocol: in peer-to-peer or gossip-style topologies, estimating the same global norm would require additional communication or a different decentralized estimator.

\paragraph{Normalized learning rate.} A learning rate of the form

\begin{equation}
\eta \eta_t \sim \frac{\eta_0}{1+\hat{G}_t}
\end{equation}
satisfies the normalization condition in our bounds up to stochastic error. This adjustment can be implemented with negligible communication overhead, requiring each client to transmit only a single scalar per iteration.

\backmatter
\cleardoublepage
\phantomsection
\addcontentsline{toc}{chapter}{Bibliography}
\bibliography{biblio}

\end{document}